\documentclass[11pt,a4paper]{article}
\usepackage[T1]{fontenc}
\usepackage{lmodern,microtype,amsmath,amsfonts,amssymb,amsthm,mathrsfs,mathtools}
\usepackage{booktabs,array,tabularx,longtable,enumitem,xcolor,needspace,fancyhdr}
\usepackage{tikz}
\usetikzlibrary{arrows.meta,calc}
\usepackage[left=22mm,right=22mm,top=29mm,bottom=29mm,headheight=14pt,headsep=8mm]{geometry}
\usepackage[colorlinks=true,linkcolor=teal!42!black,urlcolor=teal!50!black,
 citecolor=teal!42!black,bookmarksnumbered=true,bookmarksdepth=2,pdfauthor={Qi Chen, Nader Masmoudi, Dongyi Wei, Zhifei Zhang},
 pdftitle={Transition threshold conjecture for the pipe Poiseuille flow}]{hyperref}
\AtBeginDocument{\setlength{\abovedisplayskip}{11pt plus 2pt minus 2pt}%
 \setlength{\belowdisplayskip}{11pt plus 2pt minus 2pt}%
 \setlength{\abovedisplayshortskip}{5pt plus 1pt}%
 \setlength{\belowdisplayshortskip}{8pt plus 2pt minus 1pt}}
\allowdisplaybreaks[2]
\numberwithin{equation}{section}
\newtheoremstyle{pipe-result}{12pt plus 2pt minus 1pt}{5pt plus 1pt}%
 {\normalfont}{}{\bfseries}{.}{0.6em}{}
\theoremstyle{pipe-result}
\newtheorem{theorem}{Theorem}[section]
\newtheorem{proposition}[theorem]{Proposition}
\newtheorem{lemma}[theorem]{Lemma}
\newtheorem{corollary}[theorem]{Corollary}
\newtheorem{definition}[theorem]{Definition}
\newtheorem{remark}[theorem]{Remark}
\AddToHook{env/lemma/before}{\Needspace{3.5\baselineskip}}
\AddToHook{env/proposition/before}{\Needspace{4\baselineskip}}
\AddToHook{env/theorem/before}{\Needspace{4\baselineskip}}
\title{Transition threshold conjecture\\[3pt]for the pipe Poiseuille flow}
\author{Qi Chen\textsuperscript{1}\qquad Nader Masmoudi\textsuperscript{2,3}\qquad
Dongyi Wei\textsuperscript{4}\qquad Zhifei Zhang\textsuperscript{4}}
\date{}
\newcommand{\authormail}[1]{\href{mailto:#1}{\nolinkurl{#1}}}
\newcommand{\proofpart}[3]{\clearpage\part{#1}\label{#2}\noindent #3\par\medskip}

\newcommand{\WeightedTimeNorm}[3]{\lVert #1\rVert_{L^2_{#2} #3}}
\newcommand{\MeasureDensity}{w_m}
\newcommand{\AxisPoloidalOp}{\Delta_{1,l}}

\providecommand{\PlanePoint}{y}                 
\providecommand{\PhysicalPoint}{x}              
\providecommand{\CoordinateMap}{X}              
\providecommand{\InverseCoordinateMap}{Y}       
\providecommand{\ScaledRadius}{\varrho}         
\providecommand{\WallDistance}{\varsigma}       
\providecommand{\WallCoordinate}{\tilde\varsigma}
\providecommand{\SquaredWallDistance}{\mathfrak d}
\providecommand{\CriticalCoordinate}{\varpi}    
\providecommand{\ScaledFrequency}{\hat\xi}
\providecommand{\ScaledSourceFrequency}{\hat\zeta}
\providecommand{\AiryAbscissa}{x}
\providecommand{\LogRadius}{\upsilon}           
\providecommand{\WeightedGradient}{\mathscr G}
\providecommand{\SpinGraph}{\mathscr S}
\providecommand{\PoloidalGraph}{\mathscr P}
\providecommand{\PoloidalSize}{N_{\mathrm{pol}}}
\providecommand{\ToroidalSize}{N_{\mathrm{tor}}}
\providecommand{\VelocitySpace}{\mathcal X}
\providecommand{\ForcingSpace}{\mathcal Y}

\begin{document}
\thispagestyle{plain}
\vspace*{7mm}
\begin{center}\makeatletter
 {\LARGE\bfseries\@title\par}
 \vspace{6mm}
 {\large\@author\par}
\makeatother\end{center}
\vspace{8mm}

\begin{abstract}
We determine the size of a perturbation that can produce an order-one departure from the Hagen--Poiseuille flow $U_P=(1-r^2)e_3$ in a circular pipe of fixed axial period. The pressure gradient is prescribed and the velocity vanishes at the wall. For sufficiently small viscosity $\nu$, every solenoidal no-slip perturbation $h_0$ with $\|h_0\|_{H^2}\le c\nu$ generates a unique global strong solution. We prove that
\[
 \sup_{t\ge0}\|u(t)-U_P\|_{L^2}\le C\nu^{-1}\|h_0\|_{H^2}
\]
and that the nonzero axial modes decay at the rate $e^{-c_0\sqrt{\nu}\,t}$.

We first establish weighted resolvent estimates at a single axial frequency. We use them to control the forced evolution in coordinates that follow the mean crossflow. In these coordinates the nonzero modes contribute to the mean through a quadratic stress.

The exponent $1$ is sharp for uniform closeness to the fixed profile. For every $0<\beta<1$ we construct smooth, axially varying perturbations of size $o(\nu^\beta)$ in $H^2$ whose solutions leave a fixed $L^2$ neighborhood of $U_P$. The mean crossflow contains an off-center vortex. Half a turn exchanges particles whose axial speeds in the basic flow differ by an amount independent of $\nu$.
\end{abstract}
\vfill
\noindent\begin{minipage}{\linewidth}\small
\noindent\textsuperscript{1} School of Mathematical Sciences, Zhejiang University, Hangzhou 310058, China.\par
\noindent\textsuperscript{2} Courant Institute of Mathematical Sciences, New York University, New York, NY 10012, USA.\par
\noindent\textsuperscript{3} NYUAD Research Institute, New York University Abu Dhabi, Abu Dhabi, United Arab Emirates.\par
\noindent\textsuperscript{4} School of Mathematical Sciences, Peking University, Beijing 100871, China.\par
\medskip
\noindent\begin{tabular}{@{}l@{\qquad}l@{}}
 Qi Chen & \authormail{chenqi123@zju.edu.cn}\\
 Nader Masmoudi & \authormail{masmoudi@cims.nyu.edu}\\
 Dongyi Wei & \authormail{jnwdyi@pku.edu.cn}\\
 Zhifei Zhang & \authormail{zfzhang@math.pku.edu.cn}
\end{tabular}
\end{minipage}
\clearpage
\thispagestyle{plain}
\pdfbookmark[0]{Contents}{frontcontents}
\begin{center}\Large\bfseries Contents\end{center}
\begingroup
\setlength{\parskip}{0pt}
\small
\makeatletter
\renewcommand*\l@part[2]{\par\addvspace{6pt}{\bfseries\raggedright #1\par}\nobreak}
\renewcommand*\@pnumwidth{2.3em}
\renewcommand*\@tocrmarg{2.9em}
\renewcommand*\l@section{\vskip1pt\@dottedtocline{1}{0pt}{2.1em}}
\@starttoc{toc}
\makeatother
\endgroup
\clearpage

\section{Introduction}\label{eng:intro}

\subsection{Background and motivation}\label{intro:background}

The flow of a viscous fluid through a circular pipe was measured by Hagen~\cite{Hagen} and by Poiseuille; see~\cite{SuteraSkalak} for the history. A constant pressure gradient drives a parabolic velocity profile, which is called the Hagen--Poiseuille flow or the pipe Poiseuille flow. This profile is a steady solution of the Navier--Stokes equations for every Reynolds number $\mathrm{Re}$. In the experiments of Reynolds~\cite{Reynolds}, a filament of dye could remain intact or break up into eddies, depending on the conditions at the inlet and on the disturbances introduced upstream. Since then, the question of how the laminar flow in a pipe becomes unstable and passes to turbulence has been one of the main problems of hydrodynamic stability; see the monographs~\cite{DrazinReid,SHbook,Yaglom} and the reviews~\cite{Kerswell,ESHW,Mullin,Barkley,ABH}.

On the one hand, the eigenvalue analysis indicates that the Hagen--Poiseuille flow is linearly stable for every Reynolds number. The eigenvalue problem was studied for axisymmetric disturbances in~\cite{Sexl,Pekeris,CorcosSellars,DaveyDrazin} and for non-axisymmetric disturbances in~\cite{LSL,GargRouleau,SCG}, and Meseguer and Trefethen~\cite{MT} computed the spectrum up to $\mathrm{Re}=10^7$. Herron~\cite{Herron,HerronPipe} studied the stability of axisymmetric disturbances. For general three-dimensional perturbations at high Reynolds number, the linear stability was proved by Chen, Wei and Zhang~\cite{CWZpipe}. For perturbations of arbitrary size, the energy method~\cite{Serrin,JosephCarmi} gives nonlinear stability only if $\mathrm{Re}$ is below a constant, whose numerical value in~\cite{JosephCarmi} is $81.49$.

On the other hand, the flow in a pipe becomes turbulent in experiments. The onset of sustained turbulence was located at $\mathrm{Re}\approx2040$ in~\cite{AMLABH}, while the flow can be kept laminar up to $\mathrm{Re}\approx10^5$ if the disturbances are carefully controlled~\cite{Pfenninger}. Here $\mathrm{Re}$ is formed with the mean velocity and the diameter of the pipe. With the pipe radius and the centerline speed as units, it equals $\nu^{-1}$, where $\nu$ is the viscosity. Thus, the transition requires a disturbance of finite amplitude, and the critical amplitude decreases as the Reynolds number increases~\cite{DarbyshireMullin,DKN,HJM}. The discrepancy between the linear theory and the experiments, which also occurs for the plane Couette flow, is known as the Sommerfeld paradox; see~\cite{Eckert,LiLin}.

Two properties of the pipe flow help to explain this paradox. First, the laminar flow is not the only invariant state at large Reynolds number: traveling waves were computed in~\cite{FaisstEckhardt,WedinKerswell} and observed in~\cite{HofWaves}, and the boundary between the laminar and the turbulent dynamics was studied in~\cite{SEY}. Second, the linearized operator is nonnormal, so that a solution of the linearized equations may grow for a long time before it decays~\cite{TTRD,Schmid}. This transient growth is due to the Orr mechanism~\cite{Orr} and to the lift-up effect~\cite{EllingsenPalm,Landahl,Brandt}. For the Hagen--Poiseuille flow, it was computed in~\cite{BobergBrosa,Bergstrom,OSullivanBreuer,SH}. The largest energy growth found by Schmid and Henningson~\cite{SH} is of order $\mathrm{Re}^2$, and it is attained by a disturbance which is independent of the axial variable and has the angular order one.

Trefethen, Trefethen, Reddy and Driscoll~\cite{TTRD} proposed to study the size of the smallest disturbance that leads to transition as a function of the Reynolds number. The following mathematical version of this transition threshold problem was formulated by Bedrossian, Germain and Masmoudi~\cite{BGM}: given a norm $\|\cdot\|_X$, find a $\beta=\beta(X)$ such that
\begin{align*}
 \|u(0)-U_P\|_X\le c\,\mathrm{Re}^{-\beta}
 &\quad\Longrightarrow\quad\text{stability},\\
 \|u(0)-U_P\|_X\gg\mathrm{Re}^{-\beta}
 &\quad\Longrightarrow\quad\text{instability is possible}.
\end{align*}
The second line asks for examples of instability. Purely axial perturbations independent of $z$, for instance, satisfy the heat equation on the disk at every amplitude. We specify the norms and quantifiers for the pipe in Definition~\ref{eng:criterion}.

For the pipe flow, the exponent was studied by experiments and by numerical computations. Hof, Juel and Mullin~\cite{HJM} found that the ratio of the critical injection flux to the pipe flux scales as $\mathrm{Re}^{-1}$. At fixed mass flux, Peixinho and Mullin~\cite{PM} found the scaling $\mathrm{Re}^{-1}$ for jets, and $\mathrm{Re}^{-1.3}$ or $\mathrm{Re}^{-1.5}$ for push--pull disturbances, depending on the orientation of the disturbance. After converting the published data to the $L^2$ amplitude, Trefethen et al.~\cite{TCHMMN} obtained the scaling $\mathrm{Re}^{-3/2\pm0.3}$. In the computations of Mellibovsky and Meseguer~\cite{MellibovskyMeseguer}, the critical amplitude decays as $\mathrm{Re}^{-3/2}$ for an initial disturbance and as $\mathrm{Re}^{-1}$ for a localized forcing at the wall. Pringle, Willis and Kerswell~\cite{PWKseed,PWK} varied the initial kinetic energy to identify the smallest disturbances that trigger turbulence and to find disturbances that grow and localize in a long pipe; see also~\cite{PringleKerswell} and the review~\cite{KerswellNonmodal}. In sufficiently long pipes, Keuchel, Mor\'on and Avila~\cite{KMA} found a critical initial energy consistent with an $\mathrm{Re}^{-3}$ law over the range of Reynolds numbers they tested. For plane channel flows, the computations of Lundbladh, Henningson and Reddy~\cite{LHR} gave exponents between $1$ and $\frac74$, and Chapman's asymptotic analysis~\cite{Chapman} gave $\beta=1$ for plane Couette flow and, for plane Poiseuille flow, $\beta=\frac32$ for streamwise vortices and $\beta=\frac54$ for oblique waves; see also~\cite{RSBH}.

In these works, the disturbance is measured by its flux, by its energy or by the amplitude of a forcing at the wall, so that the exponents cannot be compared directly. We study Hagen--Poiseuille flow in a pipe of fixed axial period with no slip at the wall. At each viscosity, we prescribe the pressure gradient that sustains the same normalized profile. We measure the initial velocity perturbation in $H^2$, and we measure its subsequent departure by the largest $L^2$ distance from that profile over all times. The question is as follows: at what size can an initial perturbation produce a departure of order one from the parabolic profile as $\nu$ tends to zero? A transverse velocity can carry fast fluid away from the pipe axis and slower fluid toward it. This exchange can produce a large departure even when the solution eventually returns to the prescribed profile.

\subsection{Stability thresholds for shear flows}\label{intro:literature}

There has been much progress on the transition threshold problem for shear flows; see~\cite{BGMsurvey} for a survey. Table~\ref{tab:thresholds} summarizes some known results for three-dimensional flows.

\begin{table}[htbp]
\centering\small
\renewcommand{\arraystretch}{1.18}
\begin{tabularx}{\linewidth}{@{}l l l >{\raggedright\arraybackslash}X l@{}}
\toprule
Flow & Domain & Boundary condition & Size of the perturbation & Reference\\
\midrule
Couette & $\mathbb T\times\mathbb R\times\mathbb T$ & none & $c\nu$ in a Gevrey class & \cite{BGMbelow}\\
Couette & $\mathbb T\times\mathbb R\times\mathbb T$ & none & $c\nu^{3/2}$ in $H^\sigma$, $\sigma>\frac92$ & \cite{BGM}\\
Couette & $\mathbb T\times\mathbb R\times\mathbb T$ & none & $c\nu$ in $H^2$ & \cite{WZ}\\
Couette & $\mathbb T\times(-1,1)\times\mathbb T$ & no-slip & $c\nu$ in $H^2$ & \cite{CWZcouette}\\
Kolmogorov & three-dimensional torus & none & $c\nu^{7/4}$ in $H^2$ & \cite{LWZ}\\
plane Poiseuille & $\mathbb T\times(-1,1)\times\mathbb T$ & no-slip & $c\nu^{7/4}$ in $H^4$ & \cite{CDLZ}\\
pipe Poiseuille & $D\times\mathbb T_{L_z}$ & no-slip & $c\nu$ in $H^2$ & Theorem~\ref{eng:main}\\
\bottomrule
\end{tabularx}
\caption{Sufficient size of the initial velocity perturbation for the nonlinear stability of some three-dimensional flows.}\label{tab:thresholds}
\end{table}

\paragraph{Monotone flows.}
Romanov~\cite{Romanov} proved that the plane Couette flow is linearly stable for every Reynolds number. For the two-dimensional Couette flow in $\mathbb T\times\mathbb R$, the perturbation may have a size independent of $\nu$ in a Gevrey class~\cite{BMV}. In Sobolev spaces, the sizes $c\nu^{1/2}$ and $c\nu^{1/3}$ were obtained in~\cite{BVW} and in~\cite{MasmoudiZhao,WeiZhangTwoD}, respectively, while the size $\nu^{1/2}$ is sharp for vorticity perturbations in $H^1_xL^2_y$~\cite{LMZ}. In a finite channel with the no-slip boundary condition, Chen, Li, Wei and Zhang~\cite{CLWZ} incorporated the boundary layer into the space-time estimates and proved the stability for $H^2$ perturbations of size $c\nu^{1/2}$; see~\cite{BHIW} for the Navier boundary condition.

In three dimensions, the lift-up effect may amplify the streamwise average of the velocity by a factor of order $\nu^{-1}$. In $\mathbb T\times\mathbb R\times\mathbb T$, Bedrossian, Germain and Masmoudi proved the stability for perturbations of size $c\nu$ in a Gevrey class~\cite{BGMbelow}, described the solutions above this size~\cite{BGMabove}, and obtained the size $c\nu^{3/2}$ in $H^\sigma$ with $\sigma>\frac92$~\cite{BGM}. Wei and Zhang~\cite{WZ} reached the size $c\nu$ in $H^2$. In a finite channel with the no-slip boundary condition, Chen, Wei and Zhang~\cite[Theorem~1.4]{CWZcouette} proved the stability for $H^2$ perturbations of size $c\nu$ and separated the streamwise mean from the fluctuations, which decay on the time scale $\nu^{-1/3}$. The perturbed streamwise velocity $V=y+\bar u^1(t,y,z)$ serves as a new transverse coordinate in~\cite[Section~3.2]{CWZcouette}. For a circular cross-section, the displacement has two components, and the derivative of the basic profile vanishes at the axis.

\paragraph{Flows with critical points.}
At a nondegenerate critical point of the profile, the mixing is weaker, and the decay rate of the nonzero modes changes from $e^{-c\nu^{1/3}t}$ to $e^{-c\nu^{1/2}t}$. For the linearized equations around the Kolmogorov flow, this rate was conjectured by Beck and Wayne~\cite{BeckWayne} and proved in~\cite{IMM,WZZ}. For the three-dimensional Kolmogorov flow, Li, Wei and Zhang~\cite{LWZ} proved the stability for $H^2$ perturbations of size $c\nu^{7/4}$. For the two-dimensional Kolmogorov flow on a torus whose streamwise period is shorter than its transverse period, Chen, Jia, Wei and Zhang~\cite{CJWZ} used the vorticity depletion at the critical points and proved the relaxation toward a shear flow for $H^3$ vorticity perturbations of size $c\nu^{1/3}$.

For the two-dimensional Poiseuille flow, the sizes $\nu^{3/4+}$ and $\nu^{2/3+}$ were obtained in $\mathbb T\times\mathbb R$ in~\cite{CZEW} and in~\cite{DelZotto}, respectively, and the sizes $c\nu^{3/4}$ and $c\nu^{2/3}$ were obtained in a finite channel with the Navier-slip boundary condition in~\cite{DingLin} and in~\cite{DingLinChannel}. For symmetric flows in a finite channel with the no-slip boundary condition, Chen, Li, Shen and Zhang~\cite{CLSZ} proved the stability for $H^5$ velocity perturbations of size $c\nu^{2/3}$; see~\cite{LZZ,ChenX} for other recent results. For the three-dimensional plane Poiseuille flow in a finite channel with the no-slip boundary condition, Chen, Ding, Lin and Zhang~\cite[Theorem~1.1]{CDLZ} proved the stability for $H^4$ velocity perturbations of size $c\nu^{7/4}$, where the nonzero streamwise modes decay on the time scale $\nu^{-1/2}$. In contrast to the pipe flow, the plane Poiseuille flow is linearly unstable at high Reynolds number for suitable long waves~\cite{Orszag,GGN}.

The enhanced dissipation was also studied for passive scalars in~\cite{CKRZ,BCZ} and for the Oseen vortices in~\cite{LWZoseen,Gallay}.

\paragraph{The pipe flow.}
\AA s\'en and Kreiss~\cite{AsenKreiss} bounded the resolvent in large parts of the unstable half-plane. Chen, Wei and Zhang proved the spectral stability for general three-dimensional perturbations at high Reynolds number~\cite[Theorem~1.1 and the following remark]{CWZpipe}. If $\mathcal L$ denotes the linearized generator and $\ell_0>0$ is fixed, their bounds imply
\[
 \sup\Re\sigma(\mathcal L)\le-c_{\ell_0}\nu,\qquad
 \sup\Re\sigma(\mathcal L|_{\operatorname{ran}P_{\ne}})
          \le-c_{\ell_0}\sqrt{\nu}.
\]
Here $P_{\ne}$ is the projection onto the nonzero axial modes. For the stationary problem in an infinitely long pipe, Wang and Xie proved the structural stability of the Hagen--Poiseuille flow under sufficiently small axisymmetric $L^2$ forcing, with an $H^{5/3}$ bound uniform in the prescribed flux~\cite[Theorem~1.2]{WX}, and the existence of large axisymmetric solutions~\cite{WXlarge}. For a passive scalar transported by the pipe flow, the Taylor dispersion~\cite{Taylor} and the enhanced dissipation were studied in~\cite{CZG,CZDL}.

For the nonlinear evolution in a periodic pipe, Goel~\cite[Theorems~1.2 and~1.3]{Goel} obtained two sufficient smallness conditions,
\[
 \|h_0\|_{H^3}\le c\nu^{135/32}
 \qquad\text{or}\qquad
 \|h_0\|_{H^1}\le c\nu^{45/8}.
\]
Our smallness condition is $\|h_0\|_{H^2}\le c\nu$. The initial regularities and the norms used to measure decay differ in these results.

To see what is needed for the nonlinear estimates, we fix a nonzero axial frequency $l$. Let $\mathbb P_l=I-P_l$ be the orthogonal projection onto solenoidal fields with vanishing normal trace, where $P_l$ is the projection onto gradients in~\eqref{engfr:neumann}. For a smooth force $F$ of compact support in time we have, for $\Re\zeta$ sufficiently large,
\[
 v_t=\mathcal L_l v+\mathbb P_l F
 \quad\Longrightarrow\quad
 (\zeta-\mathcal L_l)\widehat v(\zeta)=v(0)+\mathbb P_l\widehat F(\zeta).
\]
The spectral inequalities locate the possible singularities of the resolvent $(\zeta-\mathcal L_l)^{-1}$. To bound the response to the nonlinear force $F$, we also need the size of the resolvent, uniformly in $\nu$ and in $l$. Part~I provides these bounds at low axial frequencies, and Part~II converts them into estimates for the evolution. Part~III uses the evolution estimate to control the nonlinear terms.

\subsection{The fixed-profile stability problem}\label{intro:problem}

We write $\PhysicalPoint=(\PhysicalPoint_1,\PhysicalPoint_2)$ for the position in the unit disk $D=\{\PhysicalPoint\in\mathbb R^2:|\PhysicalPoint|<1\}$ and $z$ for the distance along the pipe. A velocity $u=(u_h,u_3)$ has the transverse part $u_h=(u_1,u_2)$ and the axial part $u_3$ in the direction $e_3=(0,0,1)$. We fix the axial period $L_z=2\pi/\ell_0$ and write $\mathbb T_{L_z}=\mathbb R/L_z\mathbb Z$ and $\mathcal O=D\times\mathbb T_{L_z}$. With the pipe radius and the centerline speed as units, the velocity $u$ and the periodic part $p$ of the pressure satisfy
\begin{equation}\label{eng:NS}
 \begin{aligned}
  \partial_t u+(u\cdot\nabla)u-\nu\Delta u+\nabla p &=4\nu e_3,
  &\operatorname{div}u&=0 &&\text{in }\mathcal O,\\
  u|_{\partial D}&=0, & u|_{t=0}&=U_P+h_0 .
 \end{aligned}
\end{equation}
Here the force $4\nu e_3$ represents the prescribed pressure gradient, and $\nu$ is the inverse Reynolds number. The corresponding steady velocity is
\[
 U_P(\PhysicalPoint)=W(\PhysicalPoint)e_3,\qquad
 W(\PhysicalPoint)=1-|\PhysicalPoint|^2,\qquad -\Delta W=4,\qquad W|_{\partial D}=0 .
\]
We write $h=u-U_P$ and $\mathcal Q(t)=L_z^{-1}\int_{\mathcal O}h_3$ for the excess flux. The wall is $\partial D\times\mathbb T_{L_z}$, with the outward normal $\mathbf n$. Since $-\nu\Delta W=4\nu$, the third component of \eqref{eng:NS} becomes
\[
 \partial_th_3+(u\cdot\nabla)u_3-\nu\Delta h_3+\partial_zp=0 .
\]
By the no-slip condition and the axial periodicity, we have
\[
 \int_{\mathcal O}(u\cdot\nabla)u_3
 =\int_{\mathcal O}\nabla\cdot(u\,u_3)
 =\int_{\partial D\times\mathbb T_{L_z}}u_3\,u\cdot\mathbf n=0,
 \qquad \int_{\mathcal O}\partial_zp=0 .
\]
Integrating the equation for $h_3$ over $\mathcal O$, we find that only the wall stress contributes to the change of the flux:
\[
 L_z\mathcal Q'(t)=\nu\int_{\mathcal O}\Delta h_3
 =\nu\int_{\partial D\times\mathbb T_{L_z}}\partial_{\mathbf n}h_3\,dS .
\]

All functions are periodic in $z$, and the zero trace in $H^1_0(\mathcal O)$ is imposed on the lateral wall. We assume $h_0\in H^2(\mathcal O)\cap H^1_0(\mathcal O)$ and $\operatorname{div}h_0=0$. A strong solution lies in $C_{\rm loc}H^1_0\cap L^2_{\rm loc}H^2$, with $\partial_tu\in L^2_{\rm loc}L^2$.

Let $P_0 f=L_z^{-1}\int_0^{L_z} f(\cdot,z)\,dz$ denote the axial mean, and let $P_{\ne}=I-P_0$. For example, the scalar field $f(\PhysicalPoint,z)=v(\PhysicalPoint)+w(\PhysicalPoint)\cos(\ell_0z)$ has $P_0f=v$ and $P_{\ne}f=w\cos(\ell_0z)$, and integration over one period gives
\[
 \frac{1}{L_z}\|f\|_{L^2(\mathcal O)}^2
   =\|v\|_{L^2(D)}^2+\tfrac12\|w\|_{L^2(D)}^2 .
\]
The projections act componentwise on velocities. We take the $H^2$ norm on the full period, with the Euclidean norm on
each derivative tensor. We identify $P_0h_0$ with its constant extension in $z$.
Thus
\begin{align*}
 \delta&=\|h_0\|_{H^2(\mathcal O)},\qquad
 \delta_n=\|P_{\ne}h_0\|_{H^2(\mathcal O)},\\
 \delta_a&=\|P_0h_0\|_{H^2(\mathcal O)}
          =L_z^{1/2}\|P_0h_0\|_{H^2(D)},\qquad
 \delta^2=\delta_a^2+\delta_n^2 .
\end{align*}
Both projections commute with every Cartesian derivative, and their
ranges are orthogonal in $L^2(\mathcal O)$. This gives the last identity.

Throughout this paper, the constant in $A\lesssim B$ may depend on the fixed period, on exponents and on cutoff functions; it is independent of the viscosity, the frequency and the end time unless stated otherwise. We write $A\asymp B$ if $A\lesssim B$ and $B\lesssim A$.

\subsection{Main results}\label{intro:results}
In the estimates below, $\|\cdot\|_2$ denotes the $L^2$ norm on the pipe for a three-dimensional field; for a field on the cross-section alone, we use the $L^2$ norm on $D$. Our main result is stated as follows.
\begin{theorem}[Nonlinear stability]\label{eng:main}
There exist $c,C,b_0,\nu_0>0$, depending only on $\ell_0$, such that, for $0<\nu\le\nu_0$ and $\delta\le c\nu$, system~\eqref{eng:NS} has a unique global strong solution, which converges to $U_P$ in $L^2$ as $t\to\infty$ at fixed $\nu$. For every $t\ge0$,
\begin{align}
 \|P_{\ne}u(t)\|_2
 &\le C\delta_n e^{-b_0\sqrt\nu\,t},\label{eng:physfl}\\
 \|u(t)-U_P\|_2
 &\le C\delta_n e^{-b_0\sqrt\nu\,t}
     +C\left(\frac{\delta_a}{\nu}+\frac{\delta_n^2}{\nu^2}\right).
     \label{eng:physall}
\end{align}
\end{theorem}

The proof uses the forced estimate of Part~II, which we specialize to the moving coordinates in Proposition~\ref{eng:linear}. The decay rate $e^{-b_0\sqrt\nu\,t}$ in \eqref{eng:physfl} is due to the enhanced dissipation, and the exponent $\frac12$ comes from the critical point of the profile at the axis. The factor $\nu^{-1}$ in front of $\delta_a$ in \eqref{eng:physall} is due to the lift-up effect. The quadratic stress of the nonzero modes contributes at most $C\delta_n^2/\nu$ to the transverse mean. The same lift-up estimate gives the term $C\delta_n^2/\nu^2$ in the bound for the axial velocity. Section~\ref{intro:mechanisms} explains these mechanisms on model problems.

\paragraph{The mean response and the threshold.}\label{hpIII:mean-overview}
The two initial sizes \(\delta_a\) and \(\delta_n\) measure distinct effects. The axial mean of the transverse velocity transports the parabolic profile on the viscous time scale, while the nonzero axial modes decay on the shorter scale \(\nu^{-1/2}\) and act on the mean through their quadratic stress. To measure this response, we write \(\PhysicalPoint=\CoordinateMap(\tau(t),\PlanePoint)=\PlanePoint-\eta(\tau(t),\PlanePoint)\) and \(\tau'(t)=a(\tau(t))>0\). With \(\InverseCoordinateMap(t,\PhysicalPoint)=\CoordinateMap(\tau(t),\cdot)^{-1}(\PhysicalPoint)\), the modulated profile is
\[
 U_{\mathrm{mod}}(t,\PhysicalPoint)
   =a(\tau(t))\bigl(1-|\InverseCoordinateMap(t,\PhysicalPoint)|^2\bigr)e_3 .
\]
It equals \(U_P\) at the initial time. For the smooth compatible data used in the proof of Theorem~\ref{eng:main}, the constructed coordinates give
\begin{equation}\label{hpIII:modulated-mean}
 \|P_0u(t)-U_{\mathrm{mod}}(t)\|_2
 \le C\left(\delta_a+\nu^{-1}\delta_n^2\right).
\end{equation}
In particular, when \(\delta_a=0\), the remainder of the mean relative to the modulated profile is quadratic in \(\delta_n\).

The proof uses three energies on the interval of coordinate time: \(E_1\) controls the displacement and the amplitude, \(E_2^*\) controls the remainder of the mean, and \(E_3\) controls the weighted fluctuation. We write \(E_2\le E_2^*\) for the transverse part of the mean energy and set \(B=E_1+(E_2^*+E_3)/\nu\). On an interval on which \(B\le k\) for a small fixed \(k\), the linear estimate~\eqref{eng:needed}, the mean equation and the coordinate equation give
\begin{align*}
 E_3 &\le C\delta_n+CB E_3,\\
 E_2^* &\le C\delta_a+\frac{C}{\nu}(E_2^2+E_3^2),\\
 \nu E_1 &\le C E_2+CB\,\nu E_1 .
\end{align*}
The factor \(\nu^{-1}\) in the mixed and quadratic fluctuation terms is the product of a factor \(\nu^{-1/2}\) in the product estimates and a factor \(\nu^{-1/2}\) in the forced linear estimate. Taking \(k\) small enough so that \(Ck\le1/2\), we obtain, first for the fluctuation and then for the mean and the coordinates,
\[
 E_3\lesssim\delta_n,\qquad
 E_2^*+\nu E_1\lesssim\delta_a+\nu^{-1}\delta_n^2 .
\]
Therefore, \(B\lesssim(\delta_a+\delta_n)/\nu+\delta_n^2/\nu^2\), so that these bounds improve \(B\le k\) when \(\delta\le c\nu\) with \(c\) sufficiently small. The physical reconstruction bounds the left-hand side of~\eqref{hpIII:modulated-mean} by \(CE_2^*\), and the distance between the modulated and the fixed profiles by \(CE_1\). The latter accounts for the additional factor \(\nu^{-1}\) in the mean contribution to~\eqref{eng:physall}.

\paragraph{Sharpness.}
The following definition makes precise in which sense the exponent one is sharp.

\Needspace{7\baselineskip}
\begin{definition}[Uniform stability of the fixed profile]\label{eng:criterion}
We say that the scale $\nu^\beta$ is uniformly stable in a class $\mathcal C_\nu$ if every family $h_0^\nu\in\mathcal C_\nu$ with $\|h_0^\nu\|_{H^2}=o(\nu^\beta)$ generates, for all sufficiently small $\nu$, a global strong solution satisfying
\[
 \lim_{\nu\downarrow0}\sup_{t\ge0}\|u^\nu(t)-U_P\|_{L^2(\mathcal O)}=0 .
\]
The exponent is sharp at $1$ if this property holds for $\beta=1$ and fails for every $0<\beta<1$. We use two classes of admissible data,
\[
 \mathcal C^{\rm mean}=\{h_0:P_{\ne}h_0=0\},\qquad
 \mathcal C^{\rm var}=\{h_0:P_{\ne}h_0\ne0\}.
\]
In $\mathcal C^{\rm var}$ the axial mean is unrestricted.
\end{definition}

\begin{theorem}[Sharpness]\label{eng:lower}
Fix $0<\beta<\gamma<1$. There exists a family of smooth, axially varying initial data $h_0^\nu$ whose unique global strong solutions satisfy
\[
 \delta_a\asymp\delta_n\asymp\nu^\gamma,\qquad
 t_\nu=\pi\nu^{-\gamma},\qquad
 \liminf_{\nu\downarrow0}\|u^\nu(t_\nu)-U_P\|_2>0.
\]
The same departure occurs for axially independent data of $H^2$ size $\asymp\nu^\gamma$. Combined with~\eqref{eng:physall} for $\delta=o(\nu)$, these examples give the sharp exponent $1$ in both classes of data.
\end{theorem}

Taking the supremum in time in \eqref{eng:physall}, we obtain the upper half of the criterion:
\[
 \sup_{t\ge0}\|u^\nu(t)-U_P\|_2
 \le C\big[\delta_n+\delta_a/\nu+(\delta_n/\nu)^2\big]
 \longrightarrow 0 \qquad\text{if }\delta=o(\nu).
\]
For the data of Theorem~\ref{eng:lower}, two powers of $\nu$ determine the size of the perturbation and the time at which the solution leaves the profile:
\[
 \nu^{-\beta}\delta\asymp\nu^{\gamma-\beta}\longrightarrow0,
 \qquad \nu t_\nu=\pi\nu^{1-\gamma}\longrightarrow0 .
\]
Thus, the departure occurs before one viscous time has elapsed. In the axially varying examples, the mean and nonzero modes are comparable in $H^2$. The frequency $k(\nu)$ is allowed to increase as $\nu\downarrow0$, and
\[
 \frac{\|P_{\ne}h_0^\nu\|_2^2}{\|h_0^\nu\|_2^2}
 \lesssim (1+k(\nu)^2)^{-2}\lesssim\nu^2 .
\]
The examples use a nonzero initial mean crossflow. Sharpness under the additional constraint $P_0h_0^\nu=0$ does not follow from this construction.

\paragraph{Short axial periods.}
The large axial frequencies are damped by the axial diffusion alone. When the fundamental frequency $k_0$ of an invariant subspace satisfies $\nu k_0^2\ge2$, this gives a separate estimate entirely in physical coordinates.

\begin{theorem}[Short axial periods]\label{eng:short}
Suppose that the data are invariant under $z\mapsto z+2\pi/k_0$, with
$k_0\in\ell_0\mathbb N$ and $\mu=\nu k_0^2\ge2$.
For $0<\nu\le\nu_0$ and $\delta\le c\nu$, there is a unique global strong solution, and
\begin{align*}
 \|P_{\ne}u(t)\|_2
  &\le C e^{-c_1\mu t}\|P_{\ne}h_0\|_2,\\
 \|u(t)-U_P\|_2
  &\le C e^{-c_1\mu t}\|P_{\ne}h_0\|_2
      + C e^{-c_2\nu t}\nu^{-1}(\delta_a+\delta_n^2/\mu).
\end{align*}
The constants depend only on $\ell_0$. The axially independent examples of Theorem~\ref{eng:lower} give sharpness for every family $k_0=k_0(\nu)\in\ell_0\mathbb N$ with $\nu k_0(\nu)^2\ge2$.
\end{theorem}

\paragraph{Remarks.}
\begin{enumerate}[label=(\arabic*),leftmargin=2em,itemsep=2pt]
\item \emph{The two limits.} Each solution in Theorem~\ref{eng:lower}
returns to $U_P$ at fixed $\nu$. The lower bound concerns the largest
distance from the fixed profile and makes no assertion about turbulence.
The little-$o$ hypothesis in Definition~\ref{eng:criterion} is essential.
Indeed, fix a field $V$ as in Lemma~\ref{rw02:viscous} and take
$h_0^\nu=(a\nu V,0)$ with $a>0$ fixed and sufficiently small. Then
\[
 \delta=a\nu L_z^{1/2}\|V\|_{H^2(D)}\le c\nu,\qquad
 c_*L_z^{1/2}a\le
 \|u^\nu(S/\nu)-U_P\|_{L^2(\mathcal O)}
 \le C_V a .
\]
Thus Theorem~\ref{eng:main} gives a uniform small bound at size
$c\nu$. Convergence to zero uniformly in time follows when $\delta/\nu\to0$.
\item \emph{The growth of the mean.} The energy growth of order $\mathrm{Re}^2$ found in~\cite{SH} corresponds to a factor $\mathrm{Re}$ for the velocity. The same power appears in the mean-crossflow term of \eqref{eng:physall}, since $\delta_a/\nu=\mathrm{Re}\,\delta_a$.
\item \emph{The norm of the data.} The decay estimate \eqref{eng:physfl} involves the $H^2$ norm of the data. To see why the initial derivatives matter, we fix a nonzero axial frequency. Appendix~\ref{app:transient} constructs a smooth sequence $v_N(0)$ and takes $\nu=\nu_N$ so small that, for the linearized evolution,
\[
 \|v_N(0)\|_2\lesssim N^{-1},\qquad
 \|v_N(0)\|_{H^2}\asymp N,\qquad \|v_N(N)\|_2\asymp 1 .
\]
The constants here may depend on the fixed frequency and on the chosen initial wave packet. Therefore, even at a single frequency, the kinetic energy of the data alone cannot bound the amplification uniformly in the viscosity.
\item \emph{Comparison with channel flows.} The size $c\nu$ in $H^2$ in Theorem~\ref{eng:main} is the same as the one obtained in~\cite{CWZcouette} for the plane Couette flow in a finite channel, while the decay time of the nonzero modes is $\nu^{-1/2}$ instead of $\nu^{-1/3}$. For the three-dimensional plane Poiseuille flow, whose nonzero modes have the same decay time $\nu^{-1/2}$, the sufficient size in~\cite{CDLZ} is $c\nu^{7/4}$ in $H^4$. In the pipe, the sharpness in Theorem~\ref{eng:lower} concerns the displacement of a fixed velocity profile. For this criterion, one must estimate both the transport of the profile by the axial mean and the decay of the nonzero modes.
\end{enumerate}

\subsection{Mean transport and mixing at the axis}\label{intro:mechanisms}
In this subsection, we explain the two linear mechanisms on model problems.

\paragraph{The lift-up effect.}
For $z$-independent data, we write $H=u_h$ and $g=u_3-W$. A crossflow transports the steady profile through
\[
 -H\cdot\nabla W=2\PhysicalPoint\cdot H,\qquad
 (\partial_t+H\cdot\nabla-\nu\Delta)g=2\PhysicalPoint\cdot H .
\]
Let $\lambda_D$ be the first Dirichlet eigenvalue on $D$. Taking the $L^2$ inner product of the transverse equation with $H$ and using the Poincar\'e inequality, we get
\[
 \tfrac12\tfrac{d}{dt}\|H\|_2^2=-\nu\|\nabla H\|_2^2
 \le-\nu\lambda_D\|H\|_2^2,\qquad
 \|H(t)\|_2\le e^{-\nu\lambda_Dt}\|H(0)\|_2 .
\]
Since $\operatorname{div}H=0$ and $H|_{\partial D}=0$, we have $\int_D (H\cdot\nabla g)g=0$. Taking the $L^2$ inner product of the axial equation with $g$ and using $|\PhysicalPoint|\le1$ on $D$, we get
\[
 \tfrac12\tfrac{d}{dt}\|g\|_2^2+\nu\lambda_D\|g\|_2^2
 \le 2\int_D(\PhysicalPoint\cdot H)g\le2\|H\|_2\|g\|_2 .
\]
To integrate through a zero of $\|g\|_2$, we set $G_\varepsilon=(\|g\|_2^2+\varepsilon^2)^{1/2}$. Since $G_\varepsilon G_\varepsilon'=\tfrac12\tfrac{d}{dt}\|g\|_2^2$, the identity $\|g\|_2^2/G_\varepsilon=G_\varepsilon-\varepsilon^2/G_\varepsilon$ and the bounds $\|g\|_2\le G_\varepsilon$, $\varepsilon^2/G_\varepsilon\le\varepsilon$ give
\begin{align*}
 G_\varepsilon'+\nu\lambda_D G_\varepsilon
 &\le 2\|H\|_2+\nu\lambda_D\varepsilon,\\
 e^{\nu\lambda_Dt}G_\varepsilon(t)
 &\le G_\varepsilon(0)+2t\|H(0)\|_2
                 +\varepsilon(e^{\nu\lambda_Dt}-1),
\end{align*}
where we used $e^{\nu\lambda_Ds}\|H(s)\|_2\le\|H(0)\|_2$ in the integration.
Letting $\varepsilon\downarrow0$, we obtain
\[
 \|g(t)\|_2\le e^{-\nu\lambda_D t}
       \big(\|g(0)\|_2+2t\|H(0)\|_2\big),\qquad
 \max_{t\ge0}t e^{-\nu\lambda_D t}=(e\nu\lambda_D)^{-1}.
\]
Thus, a crossflow of size $\delta_a$ can contribute as much as order $\delta_a/\nu$ to this upper bound. This linear growth on the time interval $t\lesssim\nu^{-1}$ is known as the lift-up effect. In the core of the off-center vortex constructed in Section~\ref{engsh:section}, half a turn about $q\ne0$ gives the exact displacement $W(q-y)-W(q+y)=4q\cdot y$.

\paragraph{The enhanced dissipation.}
For a nonzero axial frequency $l\in\ell_0\mathbb Z$, we consider only the transport equation $\partial_t f+W(r)\partial_z f=0$ for radial data times $e^{ilz}$. Writing $f(t,r,z)=f_l(t,r)e^{ilz}$, we have
\begin{align*}
 f_l(t,r)&=e^{-iltW(r)}f_l(0,r),\\
 \partial_r f_l(t,r)&=e^{-iltW(r)}
    \big[\partial_r f_l(0,r)+2iltr f_l(0,r)\big].
\end{align*}
The transport preserves $|f_l|$. At $r>0$, it creates a radial derivative proportional to $t$, on which the viscosity can act; at the axis, this term vanishes. Over a radial interval $[R,R+h]$, the change of speed is $W(R+h)-W(R)=-2Rh-h^2$. Balancing its magnitude times $|l|$ with the viscous rate $\nu h^{-2}$, we obtain
\[
 \begin{array}{rcll}
 \nu h^{-2}&\asymp& |l|h^2,&
       h\asymp(\nu/|l|)^{1/4}\quad (R=0),\\[3pt]
 \nu h^{-2}&\asymp& |l|Rh,&
       h\asymp(\nu/(|l|R))^{1/3}\quad (0<h\ll R).
 \end{array}
\]
At the axis, substituting $h=(\nu/|l|)^{1/4}$ into $\nu h^{-2}$ gives the rate $(\nu|l|)^{1/2}$. At fixed $l$, this predicts a decay time of order $\nu^{-1/2}$, shorter than the viscous time $\nu^{-1}$ of the mean. We refer to this phenomenon as enhanced dissipation. At an interior critical circle $r=R$, where the speed of the profile equals the phase speed of the mode, the layer has the width $(\nu/(|l|R))^{1/3}$, and it reaches the wall when $1-R$ is comparable to $h$. Part~I gives the parameter ranges used in the proof of the resolvent estimate.

\subsection{From the resolvent to the nonlinear estimates}\label{intro:series}

The terms produced by the change of coordinates need not be divergence free. We therefore estimate the velocity directly in terms of a prescribed body force. Taking the divergence of the velocity equation also introduces a pressure term at the wall. This is why Theorem~\ref{seriesI:main} controls both interior derivatives and boundary traces.

For $l\ne0$ and $\nu l^2\le2$, the resolvent estimate holds in a strip of width comparable to $\sqrt{\nu|l|}$. For $\nu l^2\ge2$, axial diffusion alone controls the shear term. Combining these two bounds, we obtain Proposition~\ref{seriesII:main}. We now give the form used in the nonlinear argument.

\paragraph{The linear input.}\label{intro:inputs}
For a general fixed period, the low axial frequencies must also be controlled. The proof uses a time $\tau$ with $d\tau/dt=a$ and a cross-sectional map $\CoordinateMap(\tau,\PlanePoint)$ fixing the wall. We write $A=(D_{\PlanePoint}\CoordinateMap)^{-1}$, $G=AA^{\mathsf T}$ and $J=\det A$. The energy $E_1(T)$ of Section~\ref{engnl:section} measures the deviation from $\CoordinateMap=\PlanePoint$, $a=1$ up to the coordinate time $T$. In the resulting equation for a fluctuation $V$, the pressure coefficient is $\mathsf H=(aJ)^{-1}\operatorname{diag}(G,1)$.

\Needspace{17\baselineskip}
\begin{proposition}[Evolution along the mean crossflow]\label{eng:linear}
Let the coordinates satisfy~\eqref{engnl:gauge} with $\eta|_{\partial D}=0$, $\CoordinateMap(0,\PlanePoint)=\PlanePoint$ and $a(0)=1$. Set $s=1/2$. There exist $\nu_0,e_*,\epsilon,C>0$, depending only on $\ell_0$, such that, for $0<\nu\le\nu_0$ and $E_1(T)\le e_*$, the following estimate holds with $b=\epsilon\sqrt\nu$. Let the solenoidal no-slip datum $V(0)\in H^2$ and the force $F$ have zero axial mean, with $e^{2b\tau}F\in L^2(0,T;\ForcingSpace)$. Then the solution of
\[
 \begin{aligned}
 V_\tau+W\partial_zV-2(\PlanePoint\cdot V_h)e_3
     -\tfrac{\nu}{a}(G:D_{\PlanePoint}^2+\partial_z^2)V+\mathsf H\nabla p&=F,\\
 \operatorname{div}V=0,\qquad V|_{\partial D}&=0
 \end{aligned}
\]
satisfies, on $[0,T]$,
\begin{equation}\label{eng:needed}
 \|e^{b\tau}V\|_{L^\infty \VelocitySpace}+\sqrt\nu\|e^{2b\tau}\nabla V\|_{L^2\VelocitySpace}
 \le C\left(\|V(0)\|_{H^2}+\nu^{-1/2}\|e^{2b\tau}F\|_{L^2\ForcingSpace}\right).
\end{equation}
The constant is independent of $T$. No divergence or boundary condition is imposed on $F$.
\end{proposition}

\begin{proof}
Let $g=\operatorname{tr}G$. By~\eqref{engnl:gauge}, $a_\tau=4\nu/a-2\nu g(\tau,0)$. Since $A=(I-D_{\PlanePoint}\eta)^{-1}$ and $G=AA^{\mathsf T}$, we have for $E_1(T)$ sufficiently small
\begin{align*}
 \nu^{-1}|a_\tau|
 &\le 4|a^{-1}-1|+2|g(\tau,0)-2|\\
 &\lesssim |a-1|+\|D_{\PlanePoint}\eta\|_\infty
 \lesssim |a-1|+\|\eta\|_{H^3(D)} .
\end{align*}
Here we used $H^3(D)\hookrightarrow W^{1,\infty}(D)$ and
$\|\eta\|_{H^3}\lesssim\|\eta\|_2+\|D_{\PlanePoint}^3\eta\|_2$.
The remaining terms of~\eqref{seriesII:coef-size} occur in $E_1(T)$.
Extend $\eta$ by zero outside $D$. The zero trace gives a Lipschitz
extension with constant $\|D_{\PlanePoint}\eta\|_\infty<1/2$.
For each $\PhysicalPoint\in D$ the contraction
$\PlanePoint\mapsto\PhysicalPoint+\eta(\PlanePoint)$ has a unique fixed
point, necessarily in $D$. Also $\det(I-D_{\PlanePoint}\eta)>0$.
Consequently $e_T\le C_0 E_1(T)$. Choosing $e_*$ here at most $C_0^{-1}$ times the smallness constant in Proposition~\ref{seriesII:main}, we obtain~\eqref{eng:needed} from~\eqref{evol:estimate}.
\end{proof}

Here \(\VelocitySpace\) is the velocity space and $\ForcingSpace$ is the forcing space; their precise derivative weights are given in Section~\ref{engnl:section}. For example, with $w=r^{-1/2}$ and $\Omega=\partial_\theta$ acting on Cartesian components, the force is measured by
\[
 \|F\|_{\ForcingSpace}^2=\|w F_h\|_2^2+\|w\Omega F_h\|_2^2
        +\|rw\partial_z F_h\|_2^2+\|rw\partial_z F_3\|_2^2 .
\]
The coordinate, mixed and quadratic forces are all measured in this space.

\subsection{Proof map}\label{intro:proofmap}
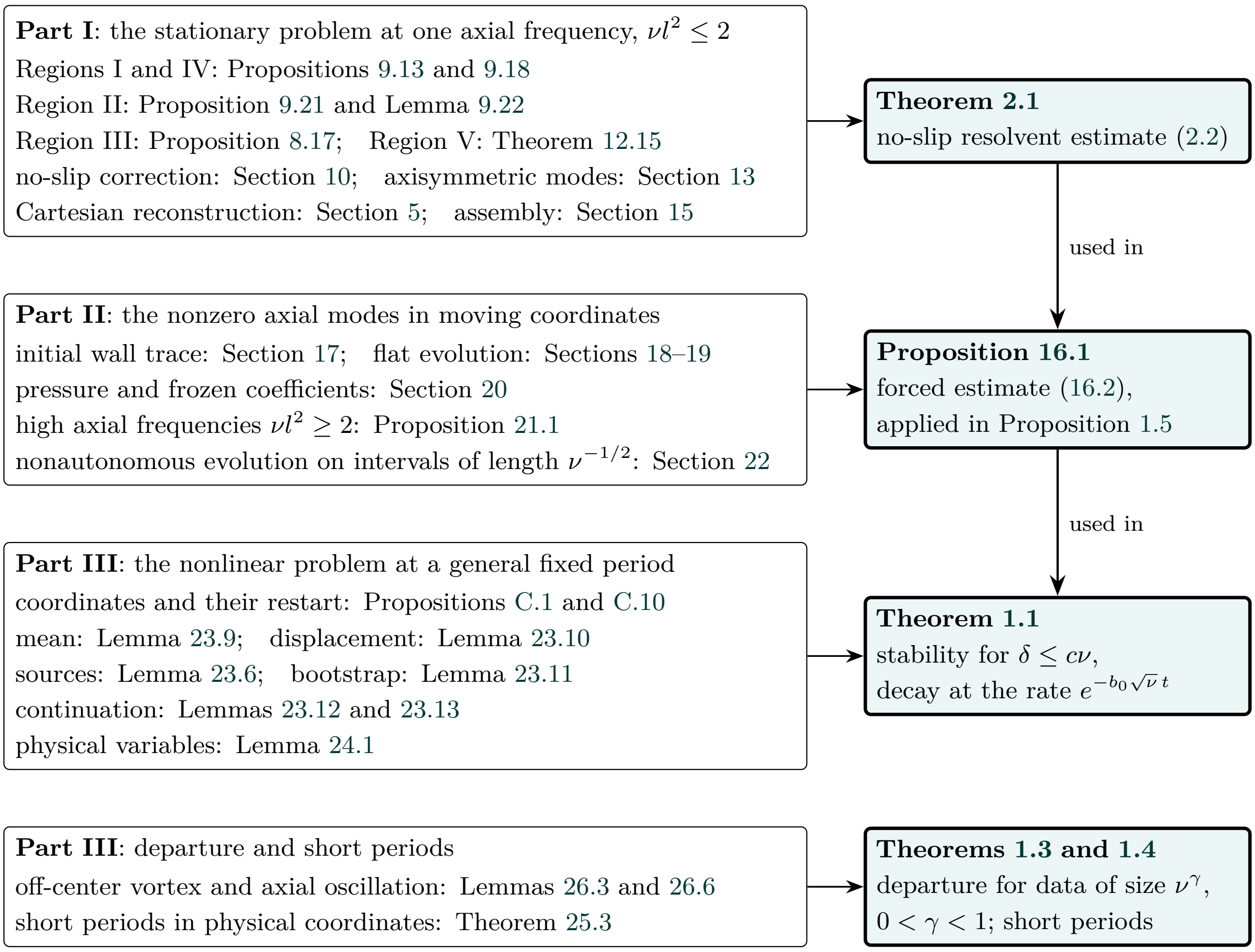
\begin{figure}[htbp]
\centering
\begin{tikzpicture}[
  font=\footnotesize,
  ing/.style={draw, rounded corners=2pt, text width=97mm, inner sep=4pt, align=left},
  res/.style={draw, very thick, rounded corners=2pt, fill=teal!7, text width=45mm, inner sep=4pt, align=left},
  arr/.style={-{Stealth[length=2.2mm]}, semithick},
  dep/.style={-{Stealth[length=2.6mm]}, thick}
]
\node[ing, anchor=north west] (I) at (0,0) {%
 \textbf{Part I}: the stationary problem at one axial frequency, $\nu l^2\le2$\\[1pt]
 Regions I and IV: Propositions~\ref{rw10:leftphys} and~\ref{rw10:wallphys}\\
 Region II: Proposition~\ref{rw10:axcoupled} and Lemma~\ref{rw10:axwallcorrection}\\
 Region III: Proposition~\ref{rw09:coupled};\quad Region V: Theorem~\ref{rw13:coupling}\\
 no-slip correction: Section~\ref{eng:wallassembly};\quad axisymmetric modes: Section~\ref{engax:sec}\\
 Cartesian reconstruction: Section~\ref{engrec:section};\quad assembly: Section~\ref{seriesI:assembly}};
\node[res, anchor=west] (RI) at ($(I.east)+(7mm,0)$) {\textbf{Theorem~\ref{seriesI:main}}\\ no-slip resolvent estimate \eqref{seriesI:graph}};
\draw[arr] (I.east) -- (RI.west);

\node[ing, anchor=north west] (II) at ($(I.south west)+(0,-7mm)$) {%
 \textbf{Part II}: the nonzero axial modes in moving coordinates\\[1pt]
 initial wall trace: Section~\ref{engt:section};\quad flat evolution: Sections~\ref{engax:time-section}--\ref{engb:bridge}\\
 pressure and frozen coefficients: Section~\ref{evol:pressure}\\
 high axial frequencies $\nu l^2\ge2$: Proposition~\ref{rw16:main}\\
 nonautonomous evolution on intervals of length $\nu^{-1/2}$: Section~\ref{eng:evolution}};
\node[res, anchor=west] (RII) at ($(II.east)+(7mm,0)$) {\textbf{Proposition~\ref{seriesII:main}}\\ forced estimate \eqref{evol:estimate},\\ applied in Proposition~\ref{eng:linear}};
\draw[arr] (II.east) -- (RII.west);

\node[ing, anchor=north west] (III) at ($(II.south west)+(0,-7mm)$) {%
 \textbf{Part III}: the nonlinear problem at a general fixed period\\[1pt]
 coordinates and their restart: Propositions~\ref{rw22:inverse} and~\ref{rw22:restart}\\
 mean: Lemma~\ref{rw04:mean};\quad displacement: Lemma~\ref{rw04:displacement}\\
 sources: Lemma~\ref{rw04:products};\quad bootstrap: Lemma~\ref{rw04:bootstrap}\\
 continuation: Lemmas~\ref{rw04:continue} and~\ref{rw04:approx}\\
 physical variables: Lemma~\ref{rw20:physical}};
\node[res, anchor=west] (RIII) at ($(III.east)+(7mm,0)$) {\textbf{Theorem~\ref{eng:main}}\\ stability for $\delta\le c\nu$,\\ decay at the rate $e^{-b_0\sqrt\nu\,t}$};
\draw[arr] (III.east) -- (RIII.west);

\node[ing, anchor=north west] (IV) at ($(III.south west)+(0,-7mm)$) {%
 \textbf{Part III}: departure and short periods\\[1pt]
 off-center vortex and axial oscillation: Lemmas~\ref{rw02:turn} and~\ref{rw02:persist}\\
 short periods in physical coordinates: Theorem~\ref{rw03:nonlinear}};
\node[res, anchor=west] (RIV) at ($(IV.east)+(7mm,0)$) {\textbf{Theorems~\ref{eng:lower} and~\ref{eng:short}}\\ departure for data of size $\nu^\gamma$,\\ $0<\gamma<1$; short periods};
\draw[arr] (IV.east) -- (RIV.west);

\draw[dep] (RI.south) -- node[right, align=left, font=\scriptsize] {used in}  (RII.north);
\draw[dep] (RII.south) -- node[right, align=left, font=\scriptsize] {used in} (RIII.north);
\end{tikzpicture}
\caption{Dependence of the main estimates. The proof of Theorem~\ref{eng:main} uses Proposition~\ref{seriesII:main}, whose proof uses Theorem~\ref{seriesI:main}; the endpoint $\beta=1$ in the sharpness criterion of Definition~\ref{eng:criterion} uses Theorem~\ref{eng:main}.}\label{fig:proofmap}
\end{figure}

Figure~\ref{fig:proofmap} indicates where the estimates enter the proof. For the nonlinear argument one may first take Proposition~\ref{eng:linear} as given and proceed to Section~\ref{engnl:section}. The short-period estimate in Section~\ref{enghi:section} and the
departure construction in Section~\ref{engsh:section} use the physical
equations directly. Theorem~\ref{eng:main} supplies the upper bound at
the endpoint in Definition~\ref{eng:criterion}.

\paragraph{The proof of Theorem~\ref{eng:main}.} The argument has five steps.
\begin{enumerate}[label=(\arabic*),leftmargin=2em,itemsep=2pt]
\item \emph{Coordinates.} Starting from the identity, Proposition~\ref{rw22:restart} constructs the coordinates $\PhysicalPoint=\CoordinateMap(\tau,\PlanePoint)=\PlanePoint-\eta(\tau,\PlanePoint)$, $d\tau/dt=a$, in the gauge~\eqref{engnl:gauge}, and continues them across every finite endpoint at which their energy remains small. The linear estimate behind the displacement bound is Proposition~\ref{rw22:inverse}.
\item \emph{Mean and displacement.} On a coordinate interval on which $E_1\le k_0$, Lemmas~\ref{rw04:mean} and~\ref{rw04:displacement} give
\[
 E_2^*\le C\delta_a+C\nu^{-1}(E_2^2+E_3^2),\qquad
 E_1\le C\nu^{-1}E_2+C(E_1+\nu^{-1}E_2)E_1 .
\]
\item \emph{Fluctuation.} The fluctuation $V$ solves the equation of Proposition~\ref{eng:linear} with the coordinate, mixed and quadratic sources, and Lemma~\ref{rw04:products} bounds these sources in $\ForcingSpace$ by products of the three energies. Inserting these bounds into~\eqref{eng:needed}, we obtain $E_3\le C\delta_n+CBE_3$.
\item \emph{Bootstrap.} If $B\le k$ and $\delta\le c\nu$, Lemma~\ref{rw04:bootstrap} gives
\[
 E_3\le C\delta_n,\qquad E_2^*+\nu E_1\le C(\delta_a+\delta_n^2/\nu),
 \qquad\text{hence}\qquad B\le C\Big(\frac{\delta_a+\delta_n}{\nu}+\frac{\delta_n^2}{\nu^2}\Big)\le k/2
\]
after $c$ is decreased. A continuity argument in the upper endpoint of the coordinate interval, together with Lemmas~\ref{rw04:continue} and~\ref{rw04:approx}, extends the solution and its coordinates to all times and passes from smooth compatible data to general no-slip data in $H^2$.
\item \emph{Physical variables.} Lemma~\ref{rw20:physical} gives
\[
 \|P_{\ne}u(t)\|_2\lesssim e^{-b\tau(t)}E_3,\qquad
 \|P_0u(t)-U_{\mathrm{mod}}(t)\|_2\lesssim E_2^*,\qquad
 \|P_0u(t)-U_P\|_2\lesssim E_2^*+E_1,
\]
and $\tau(t)\ge t/2$ since $|a-1|\le E_1$. Together with the bounds of step~(4), this gives \eqref{eng:physfl} and \eqref{eng:physall} with $b_0=\epsilon/2$.
\end{enumerate}

\paragraph{The proofs of Theorems~\ref{eng:short} and~\ref{eng:lower}.} For Theorem~\ref{eng:short}, every nonzero axial frequency satisfies $|l|\ge k_0$, so that the axial diffusion damps the fluctuation at the rate $\nu k_0^2$. Section~\ref{enghi:section} proves Theorem~\ref{rw03:nonlinear} directly in physical coordinates, and this theorem gives Theorem~\ref{eng:short}. For Theorem~\ref{eng:lower}, the axially independent data are an off-center vortex of size $d=\nu^\gamma$, whose inviscid core makes half a turn in time $\pi/d$ (Lemma~\ref{rw02:turn}). The axially varying data add a perturbation with zero axial mean, of the same size in $H^2$ and of high axial frequency, which does not destroy the departure (Lemma~\ref{rw02:persist}).

\paragraph{Organization of the paper.}\label{intro:organization}
Part~\ref{part:stationary} proves Theorem~\ref{seriesI:main} in Sections~\ref{seriesI:intro}--\ref{seriesI:assembly}.
Part~\ref{part:linear} proves Proposition~\ref{seriesII:main} in Sections~\ref{seriesII:intro}--\ref{eng:evolution}.
In Part~\ref{part:nonlinear}, Section~\ref{engnl:section} introduces the moving coordinates and the three energies and proves the estimates of steps~(2)--(4). Section~\ref{eng:proof-main} returns to the physical variables and proves Theorem~\ref{eng:main}. Section~\ref{enghi:section} proves Theorem~\ref{eng:short}, and Section~\ref{engsh:section} proves Theorem~\ref{eng:lower}. Appendices~\ref{seriesI:fredholm} and~\ref{engairy:section} treat the scalar boundary problems and the Airy integral. Appendix~\ref{egc:main} constructs the coordinates and continues them at finite times. Appendix~\ref{engaux:sec} collects the estimates on the fixed pipe, including the local theory of~\eqref{eng:NS}. Appendix~\ref{app:transient} shows, through the transient growth at a fixed axial frequency, why a uniform estimate in terms of the initial kinetic energy alone fails.

\proofpart{Weighted no-slip resolvent estimates}{part:stationary}{%
Fix a nonzero axial frequency $l$. The location of the critical circle determines the radial scale of the resolvent. We first obtain estimates on each scale and then impose both no-slip conditions at the wall.}

\section{The resolvent at one axial frequency}\label{seriesI:intro}

The force produced by the change of variables in Section~\ref{engnl:section} may have nonzero divergence and nonzero normal trace. The force norm below distinguishes its transverse and axial components. We also retain the traces needed for the pressure equation and for the initial-value problem in Part~II.

\subsection{Velocity, pressure, and data}

Let $r=|\PlanePoint|$ for $\PlanePoint\in D$. We fix a real frequency $l$ with $L=|l|\ge\ell_0$. On the periodic pipe $l\in\ell_0\mathbb Z\setminus\{0\}$. We retain the real parameter in the disk problem for the continuation argument in Lemma~\ref{rw18:real}. We write
\(D_{\PlanePoint}=(\partial_{\PlanePoint_1},\partial_{\PlanePoint_2})\), \(\nabla_l=(D_{\PlanePoint},il)\), \(\Delta_l=\Delta_{\PlanePoint}-L^2\) and
\(\mu=\nu L^2\). With \(z=il(\lambda-1)\), the equation for the velocity,
the pressure and the prescribed force is
\begin{equation}\label{seriesI:velocity}
 \begin{cases}
 il(\lambda-r^2)V-2(\PlanePoint\cdot V_h)e_3-\nu\Delta_lV+\nabla_l p=F,
       &\PlanePoint\in D,\\
 \operatorname{div}_l V=0,\qquad V|_{\partial D}=0.
 \end{cases}
\end{equation}
Here \(V_h=(V_1,V_2)\) and \(\operatorname{div}_l V
=\operatorname{div}_{\PlanePoint} V_h+ilV_3\). Let \(\Phi=-i\PlanePoint\cdot V_h\) and
\(w=r^{-1/2}\). All norms below are taken with respect to the measure \(d\PlanePoint\) on the disk, and
\(\partial_\theta\) acts on Cartesian components. The norm of a tuple is the square root of the sum of the squared norms of its entries. We define
\begin{align*}
 \|u\|_Z&=\|w(1,Lr,\partial_\theta)u\|_2,\\
 \|F\|_{\ForcingSpace}&=\|F_h\|_Z+L\|rwF_3\|_2,\\
 \|v\|_{\VelocitySpace_{1/2}}
 &=\|w(rL^2,L,r^{-1}\partial_\theta^2)v_h\|_2
     +L\|w(1,Lr,\partial_\theta)v_3\|_2 .
\end{align*}
The same norms with $w=r^{-s}$, $1/2\le s<1$, are denoted by $Z_s$, $\ForcingSpace_s$ and $\VelocitySpace_s$. In several regional sections, $\|F\|_Y$ denotes the same forcing norm, with the weight exponent fixed there.
For derivatives of the velocity, the norms act separately on the velocity
components. For a single axial mode we use
\[
 \|v_l\|_{H_l^2}^2=\sum_{j=0}^2\|\nabla_l^jv_l\|_{L^2(D)}^2
 =(1+L^2+L^4)\|v_l\|_2^2+(1+2L^2)\|D_{\PlanePoint}v_l\|_2^2
   +\|D_{\PlanePoint}^2v_l\|_2^2 .
\]
In particular, for $v=L_z^{-1/2}\sum_l v_l e^{ilz}$, Parseval's
identity gives $\|v\|_{H^2(\mathcal O)}^2=\sum_l\|v_l\|_{H_l^2}^2$.
For a trace \(d=\sum_n d_ne^{in\theta}\), we use
\(\|d\|_{H_l^{1/2}(\partial D)}^2\asymp
\sum_n(1+|n|+L)|d_n|^2\), with the same convention for tuples. We first consider
smooth regular modes and then extend the estimates in the indicated
norms. At the axis, regularity means the regularity of the underlying Cartesian
field.

\Needspace{14\baselineskip}
\begin{theorem}[Flat low axial frequency estimate]\label{seriesI:main}
Fix \(\ell_0>0\). There exist
\(\nu_0,\epsilon_1>0\) and \(C\), depending on \(\ell_0\) and on fixed
cutoffs, such that, if \(0<\nu\le\nu_0\), \(0<\mu\le2\) and
\[
 |l\Im\lambda|\le\epsilon_1\sqrt{\nu L},
\]
then the no-slip problem \eqref{seriesI:velocity} has a unique regular
solution for smooth \(F\), and its velocity extends in the estimated
norms to all \(F\in \ForcingSpace\). Uniformly in the axial and angular modes,
\begin{equation}\label{seriesI:graph}
 \nu\|\nabla_l V\|_{\VelocitySpace_{1/2}}
 +\nu\mu^{1/3}\|\nabla_l^2V\|_{\ForcingSpace}
 +\sqrt{\nu}\,L\|\Phi\|_Z
 +\nu\|(\partial_rV_h,\Delta_l\Phi)\|_{H_l^{1/2}(\partial D)}
 \le C\|F\|_{\ForcingSpace} .
\end{equation}
\end{theorem}

For smooth data, taking the divergence of the momentum equation in \eqref{seriesI:velocity} and its normal trace, we obtain
\begin{equation}\label{seriesI:pressure}
 \Delta_lp=\operatorname{div}_l F-4l\Phi,\qquad
 \partial_rp|_{\partial D}=F_r|_{\partial D}
                           +i\nu\Delta_l\Phi|_{\partial D}.
\end{equation}
Indeed, we have $\operatorname{div}_l\big(il(\lambda-r^2)V\big)=-2il\PlanePoint\cdot V_h=2l\Phi$ and $\operatorname{div}_l\big(-2(\PlanePoint\cdot V_h)e_3\big)=2l\Phi$, while $\Delta_l(\PlanePoint\cdot V_h)=\PlanePoint\cdot\Delta_lV_h+2\operatorname{div}_{\PlanePoint}V_h$ and $\operatorname{div}_{\PlanePoint}V_h=-ilV_3=0$ on $\partial D$ give $(\Delta_lV)_r=i\Delta_l\Phi$ at the wall.
We take the complex inner product linear in its first entry. For a smooth test function $q$ on the disk, Green's formula gives
\begin{align*}
 (\nabla_l p,\nabla_l q)_D
 &=-(\Delta_l p,q)_D+(\partial_rp,q)_{\partial D}\\
 &=(F,\nabla_l q)_D+4l(\Phi,q)_D
   +(\partial_rp-F_r,q)_{\partial D}\\
 &=(F,\nabla_l q)_D+4l(\Phi,q)_D
   +i\nu(\Delta_l\Phi,q)_{\partial D}.
\end{align*}
For $F\in\ForcingSpace$ this last identity makes sense on $H^1(D)$, since
\[
 |(F_3,ilq)_D|\le L\|r^{1/2}F_3\|_2
     \|r^{-1/2}\|_{L^3(D)}\|q\|_{L^6(D)}
 \lesssim\|F\|_{\ForcingSpace}\|q\|_{H^1(D)} .
\]
The force enters the pressure projection through the weak product
\((F,\nabla_l q)\). For smooth \(F\), this product contains the natural flux
\(F_r|_{\partial D}\), and for \(F\in \ForcingSpace\), it defines the data pressure
without any trace of \(F\). The volume source \(-4l\Phi\)
and the wall flux \(i\nu\Delta_l\Phi\) are then recovered from the
velocity, and the term \(\nu\|\Delta_l\Phi\|_{H_l^{1/2}(\partial D)}\)
in \eqref{seriesI:graph} measures this flux.

\subsection{Proof by spectral region}

In \eqref{seriesI:velocity}, the coefficient of \(V\) has the imaginary part
\(l(\Re\lambda-r^2)\). If \(0<\Re\lambda<1\), it vanishes at
\(R=\sqrt{\Re\lambda}\). At the axis, the balance with the viscosity gives the scale
\((\nu/L)^{1/4}\), and at an interior circle it gives
\((\nu/(LR))^{1/3}\). The interior scale reaches the wall when
\(1-\Re\lambda\) is of order \(\delta_{\rm w}=(\nu/L)^{1/3}\).
The five regions are listed in the following table, and the exact inequalities and overlaps are given in
Lemma~\ref{rw05:cover}.

\begin{center}
\begin{tabularx}{\linewidth}{@{}l l X@{}}
\toprule
Region & Location & Estimates needed for the assembly\\
\midrule
I & Left spectral tails &
  Signed energy, Cartesian graph, and wall flux.\\
II & Axis and adjoining spectrum &
  Coupled inverse regular at the axis, weighted Hessian, and wall correction.\\
III & Interior critical circle &
  General-force estimate in the localized weak norm, displacement,
  and uniform coupled reconstruction.\\
IV & Wall layer and exterior spectrum &
  Wall-weighted graph and the normalized no-slip correction.\\
V & Interior circle approaching the wall &
  Weights of the critical ring and of the wall, together with the full coupled wall moment.\\
\bottomrule
\end{tabularx}
\end{center}

For nonzero azimuthal orders, the velocity is recovered from the variables \((\Phi,\omega)\) for
the poloidal and azimuthal parts. In some regions, we use instead \((\Phi,f)\), $f=v_\theta-i v_r$ for $n\ge1$. This circular component enters the estimates for the pressure and the
viscous coupling in the regional force norms. For the axisymmetric mode, the
meridional and swirl equations separate. In each case, the projection
is applied to the original Cartesian force, so that its
normal component is kept in the weak pressure equation.

To impose the no-slip condition, we first solve an auxiliary problem
with a homogeneous condition on \(W=T\Phi\). The remaining trace is
\(\Phi_a'(1)\). If the homogeneous coupled field \(b_*\) is normalized
by unit wall vorticity, the corrected solution is
\[
  a-\frac{\Phi_a'(1)}{\Phi_{b_*}'(1)}\,b_*.
\]
For example, in Region V, we need a bound for
\(\Gamma|\Phi_a'(1)|\), the lower bound
\(|\Phi_{b_*}'(1)|\gtrsim H\), and the upper bound \(C\nu bH^{-1/2}\) for the graph norm of the homogeneous field. Here \(\Gamma=\nu bH^{-3/2}\),
and \(H\) and \(b\) are the local wall length and weight. Since
\[
 \frac{\|b_*\|_{\mathcal G}}{|\Phi_{b_*}'(1)|}\,|\Phi_a'(1)|
 \lesssim\frac{\nu bH^{-1/2}}{H}\,|\Phi_a'(1)|=\Gamma|\Phi_a'(1)|,
\]
the graph norm of the
correction is bounded by the forced data. This uses
the slope of the full coupled field, including its pressure.

The proof of Theorem~\ref{seriesI:main} uses these regional bounds, in particular
the estimate for a rough general force in Region III (Proposition~\ref{rw09:coupled}) and the
uniform moment estimate for the full coupled field in Region V (Theorem~\ref{rw13:coupling}). The remaining
part of the proof consists of the choice of a common strip in Lemma~\ref{rw20:constants},
the Cartesian reconstruction, and the comparison of the regional Hessian
weights with \(\mu^{1/3}\). The comparison between the velocity force and the scalar force,
which is used in Part~II, is stated in Lemma~\ref{rw18:rough}.

\subsection{The wall trace correction}

Let $B_c$ denote the traces common to the two problems, $B_a$
the auxiliary trace, and $T_b$ the remaining physical trace.
For the nonaxisymmetric problem of Section~\ref{engv:section},
\[
 B_c=(\Phi(1),\Omega(1)),\qquad B_a=(T\Phi)(1),\qquad T_b=\Phi'(1).
\]
With $L_\lambda$ the interior operator, solve
\[
 \begin{array}{c|ccc}
       &L_\lambda&B_c&B_a\\ \hline
   a   &F&0&0\\
   H_b &0&0&1
 \end{array}
 \qquad m=T_bH_b .
\]
If $m\ne0$, put $u=a-H_bm^{-1}T_ba$. Then
\begin{align*}
 L_\lambda u&=F,\quad B_cu=0,\quad T_bu=T_ba-mm^{-1}T_ba=0,\\
 B_au&=-m^{-1}T_ba,\qquad
 \|u-a\|_{\mathcal G}=\frac{\|H_b\|_{\mathcal G}}{|m|}\,|T_ba|.
\end{align*}
In particular the correction changes the auxiliary trace.
Thus, besides the trace estimate for the forced problem, we need a
lower bound for the homogeneous moment and an upper bound for the
homogeneous field in the same norm. For several remaining
traces, the scalar \(m\) is replaced by the matrix \(T_bH_b\). We apply this
identity to the complete coupled system after choosing the
solutions which are regular at the axis.

\subsection{Proof of the resolvent estimate by regions}
Section~\ref{eng:atlas} introduces the spectral variables and the five regions and proves that they cover the common strip (Lemma~\ref{rw05:cover}), and Section~\ref{engfr:section} treats the pressure projection and its regional weights. Section~\ref{engrec:section} reconstructs the physical velocity from the radial variables. Sections~\ref{engin:section}--\ref{eic:section} treat an interior critical circle: the scalar estimate, the helical Dirichlet equation and the clamped interior problem with its pressure feedback. Proposition~\ref{rw09:coupled} is proved in Section~\ref{eic:section}. Section~\ref{engout:section} gives the resolvent estimates at the axis, at the wall and in the exterior spectrum. Section~\ref{eng:wallassembly} combines the wall moments with the no-slip correction. Sections~\ref{engvp:section} and~\ref{engv:section} treat the transition region, where the critical circle approaches the wall, and contain Theorem~\ref{rw13:coupling}. Section~\ref{engax:sec} treats the axisymmetric modes, and Section~\ref{engb:stationary} collects the stationary scalar graph estimates used in Part~II. Section~\ref{seriesI:assembly} proves Theorem~\ref{seriesI:main}. Appendix~\ref{seriesI:fredholm} gives the Fredholm realization of the scalar boundary problems, Appendix~\ref{engaux:sec} collects the analytic estimates on the fixed pipe, and Appendix~\ref{engairy:section} treats the Airy integral at the wall.

\section[Spectral regions on the disk]{The low-frequency resolvent and its physical normalization}\label{eng:atlas}
We write $\PlanePoint=(r\cos\theta,r\sin\theta)$, and let $z$ denote the axial position.
Each cylindrical component of a Fourier mode has the form
$u_j(t,r,\theta,z)=u_{j,n,l}(t,r)e^{i(n\theta+lz)}$, where
$n\in\mathbb Z$ and $l\in\ell_0\mathbb Z$. Thus, $\partial_z$ acts
as $il$, and $W\partial_z$ acts as multiplication by $il(1-r^2)$.
We consider $l\ne0$ and set $L=|l|$. All bounds below are uniform for
real $l$ with $L\ge\ell_0$. The radial norm and the gradient are
\[
 \|f\|_s^2=\int_0^1 |r^{-s}f(r)|^2\,r\,dr,\qquad
 \|f\|_*=\|f\|_0,\qquad \nabla_l=(D_{\PlanePoint},il).
\]
Here $r\,dr$ is the area element after angular integration.

Let $\widehat u(z_*)=\int_0^\infty e^{-z_*t}u(t)\,dt$ for $\Re z_*$ large enough. The transform of $\partial_tu$ is $z_*\widehat u-u(0)$, and we move the initial
value to the forcing. To locate the radii at which the transport
has the same temporal frequency as the mode, we write $z_*=\gamma+i\xi$
and set $\gamma=\Re z_*$ in this paragraph only. Thus
\[
 \lambda=1+\frac{z_*}{il}=1+\frac{\xi}{l}-i\frac{\gamma}{l},
 \qquad
 z_*+il(1-r^2)=-l\Im\lambda+il(\Re\lambda-r^2).
\]
If $0<\Re\lambda<1$, the imaginary part of this coefficient vanishes on the critical circle $r=R=\sqrt{\Re\lambda}$. For example, for $\gamma=0$ and $\xi=-3l/4$, we have $\lambda=1/4$ and $R=1/2$. The real part of the coefficient is constant
in $r$ and equals $-l\Im\lambda=\Re z_*$. In the time estimates a nonnegative $\gamma$ instead denotes a decay rate, and the line is $z_*=-\gamma+i\xi$, so that $l\Im\lambda=\gamma$.
In these variables, the linearized momentum equation for a smooth mode is
\[
 il(\lambda-r^2)v-2(\PlanePoint\cdot v_h)e_3-\nu\Delta_l v+\nabla_l p=F,
 \qquad \operatorname{div}_l v=0,\qquad v|_{r=1}=0 .
\]
Let $\Phi=-i\PlanePoint\cdot v_h$. Since $D_{\PlanePoint}(\lambda-r^2)=-2\PlanePoint$ and $\operatorname{div}_lv=0$, the two shear terms have the same divergence:
\begin{align*}
 \operatorname{div}_l\big(il(\lambda-r^2)v\big)
 &=-2il \PlanePoint\cdot v_h,&
 \operatorname{div}_l\big(-2(\PlanePoint\cdot v_h)e_3\big)&=-2il \PlanePoint\cdot v_h .
\end{align*}
Since $\operatorname{div}_l\Delta_lv=\Delta_l\operatorname{div}_lv=0$ and $-2il\PlanePoint\cdot v_h=2l\Phi$, the pressure and its wall flux satisfy
\[
 \Delta_l p=\operatorname{div}_l F-4l\Phi,\qquad
 \partial_r p(1)=F_r(1)+\nu(\Delta_l v)_r(1).
\]
The second identity is the normal component of the momentum equation at the wall, where the velocity vanishes.

There are two radial scales near a zero of the imaginary coefficient.
At $r=R+y$, we have $\Re\lambda-r^2=-2Ry-y^2$. On a layer of width $h$,
$\nu\partial_r^2$ has size $\nu h^{-2}$. Balancing this with the
variation of $l r^2$ across the layer, we obtain
\[
 \begin{array}{lll}
 R=0:&\nu h^{-2}=Lh^2,&h=(\nu/L)^{1/4},\\[2pt]
 0<h\ll R:&\nu h^{-2}=LRh,&h=(\nu/(LR))^{1/3}.
 \end{array}
\]
The two lengths agree when $R$ is of order $(\nu/L)^{1/4}$, since $(\nu/(LR))^{1/3}=R$ if and only if $R^4=\nu/L$. In this case,
$\Re\lambda$ is of order $\sqrt{\nu/L}$. Near the wall, $R$ is of
order one and $1-R=(1-\Re\lambda)/(1+R)$. Therefore, the interior
critical layer reaches the wall when $1-\Re\lambda$ is of order
$(\nu/L)^{1/3}$. These balances explain the cutoffs in the following
table. The spectral strip is $|l\Im\lambda|\le\epsilon_1\sqrt{\nu L}$,
and the low-frequency condition is $\nu L^2\le2$. We write
\[
 \mu=\nu L^2,\qquad t_0=\nu/L,\qquad x_0=\nu L^3,\qquad
 \delta_w=t_0^{1/3},\qquad \lambda_r=\Re\lambda .
\]

\begin{lemma}[Coverage of the common strip]\label{rw05:cover}
Fix $C_0>8$ and $0<c_0<1/2$, and restrict $\nu_0$ so that $\delta_w<c_0$ for $L\ge\ell_0$.
Then, for $0<\mu\le2$, every value of $\lambda_r$ belongs to at least one row of the following table.
\end{lemma}
\begin{center}
\renewcommand{\arraystretch}{1.32}
\begin{tabularx}{\linewidth}{@{}l l X@{}}
\toprule
Region & Parameter range & Spectral condition \\
\midrule
I   & $x_0\ge4$ & $\lambda_r\le\mu^2$ \\
    & $x_0\le4$ & $\lambda_r\le-L^{-2}$ \\
II  & $x_0\le C_0$ & $-L^{-2}\le\lambda_r\le C_0\sqrt{t_0}$ \\
III & $x_0\ge C_0$ & $\mu^2\le\lambda_r\le1-c_0$ \\
    & $x_0\le C_0$ & $\max(\mu^2,C_0\sqrt{t_0})\le\lambda_r\le1-c_0$ \\
IV  & all $x_0$ & $1-\delta_w\le\lambda_r$ \\
V   & all $x_0$ & $1-c_0\le\lambda_r\le1-\delta_w$ \\
\bottomrule
\end{tabularx}
\end{center}
\begin{proof}
Since $0<\delta_w<c_0$, Regions V and IV cover $[1-c_0,\infty)$.
Let $a$ denote the left endpoint
of the applicable row of III, that is,
\[
 a=\begin{cases}
 \max\{\mu^2,C_0\sqrt{t_0}\},&x_0\le C_0,\\
 \mu^2,&x_0>C_0 .
 \end{cases}
\]
We claim that I and II cover $(-\infty,a]$.
If $x_0\le4$, by $\mu^2=\nu^2L^4$ and $\sqrt{t_0}=\nu^{1/2}L^{-1/2}$, we have
\[
 \frac{\mu^2}{\sqrt{t_0}}=(\nu L^3)^{3/2}=x_0^{3/2}\le8<C_0 .
\]
Therefore, $a=C_0\sqrt{t_0}$, and I and II cover
$(-\infty,-L^{-2}]\cup[-L^{-2},a]$. If $4<x_0\le C_0$, since $-L^{-2}<0<\mu^2$, we have
\[
 (-\infty,\mu^2]\cup[-L^{-2},C_0\sqrt{t_0}]=(-\infty,a] .
\]
If $x_0>C_0$, Region I covers $(-\infty,a]$. At $x_0=C_0$, the two rows of
III have the same lower endpoint, since
$\mu^2/\sqrt{t_0}=C_0^{3/2}>C_0$. If $a<1-c_0$, Region III covers
$[a,1-c_0]$, and if $a\ge1-c_0$, the ranges already covered overlap. This completes the proof of the lemma.
\end{proof}

In Region III, we set $R^2=\lambda_r$, $\ScaledRadius=r/R$,
$J=LR$, $t=t_0/R^4$ and $b=\Im\lambda/R^2$. Then
\begin{align*}
 tJ^4&=x_0,& tJ^3&=\frac{\mu}{R},&
 \frac{|b|}{\sqrt t}&=\frac{|l\Im\lambda|}{\sqrt{\nu L}},\\
 \nu\partial_r^2&=LR^2 t\partial_{\ScaledRadius}^2,&
 il(\lambda-r^2)&=i\operatorname{sgn}(l)LR^2(1-\ScaledRadius^2+ib).
\end{align*}
In both rows of III, we have $R^2\ge\mu^2$, so that $J=LR\ge L\mu=x_0$
and $tJ^3=\mu/R\le1$. By the other condition in each row, the diffusion parameter $t$ satisfies
\[
 \begin{aligned}
 x_0\ge C_0 &: & t=x_0/J^4&\le x_0^{-3}\le C_0^{-3},\\
 R^2\ge C_0\sqrt{t_0} &: & t=t_0/R^4&\le C_0^{-2}.
 \end{aligned}
\]
Let $h_c=(t_0/R)^{1/3}$, let $d=h_c/R=t^{1/3}$ be its ratio to $R$, and let $\mu_c=\nu/h_c^2=LR^2d$ be the corresponding diffusion rate.
By the definition of the strip and $\sqrt{\nu L}/(LR^2)=\sqrt{t_0}/R^2=\sqrt t$, we have
\[
 \frac{|l\Im\lambda|}{\mu_c}
 \le\epsilon_1\frac{\sqrt{\nu L}}{LR^2d}
 =\epsilon_1\frac{\sqrt t}{d}=\epsilon_1t^{1/6},\qquad
 (Lh_c)^3=\frac{\mu}{R}\le1 .
\]
Let $K^2=n^2+J^2$. Then $K^2d^2=(nd)^2+(Lh_c)^2$ and
$Kd=k(R)h_c$, where $k(R)=\sqrt{(n/R)^2+L^2}$ is the
tangential frequency at the critical circle. Thus, a tangential
derivative can be comparable with, or larger than, a radial derivative
of size $h_c^{-1}$, even when $Lh_c\le1$. In Sections~\ref{engin:section} and~\ref{engspin:III}, we use the multiplier estimate for small $Kd$ and the ordinary estimate for $Kd$ bounded below.

\paragraph{The physical boundary conditions.}
Let $n$ be the angular Fourier order of the cylindrical velocity components. For $n\ne0$, we define
\[
 \begin{aligned}
  \kappa^2&=n^2+L^2r^2, & k&=\kappa/r, & D_k&=(\partial_r,k),\\
  \Phi&=-i\PlanePoint\cdot v_h, & \omega&=(lr v_\theta-nv_3)/\kappa^2,&
  T&=\partial_r^2+
     \Bigl(\frac1r-\frac{2L^2r}{\kappa^2}\Bigr)\partial_r-k^2 .
 \end{aligned}
\]
Write $p=k(1)=(n^2+L^2)^{1/2}$. When the axisymmetric mode
is included we also use $p_n=(1+n^2+L^2)^{1/2}$. For $n\ne0$,
$p\le p_n\le\sqrt2\,p$. In the wall identities below the denominator
is exactly $p^2$, since
\[
 \begin{pmatrix}n&l\\ l&-n\end{pmatrix}^{\!2}=p^2I,\qquad
 \binom{v_\theta}{v_3}(1)=
 -\frac{\Phi'(1)}{p^2}\binom n l+\omega(1)\binom l{-n}.
\]
The two columns are orthogonal. Angular derivatives act on Cartesian components in the velocity norms, and Section~\ref{engrec:section} computes the shift in angular order under this change of components.

Let $W_1=T\Phi$. The auxiliary and the physical wall conditions are, respectively,
\[
  (\Phi,W_1,\omega)|_{r=1}=(0,0,0),\qquad
  (\Phi,\partial_r\Phi,\omega)|_{r=1}=(0,0,0).
\]
Let $\Phi_a$ denote the potential of the forced problem with the auxiliary wall conditions. For the homogeneous coupled solution, we impose $W_{1,h}(1)=1$ and $\Phi_h(1)=\omega_h(1)=0$. The remaining no-slip condition determines the coefficient of this homogeneous solution:
\[
 c=-\frac{\partial_r\Phi_a(1)}{\partial_r\Phi_h(1)},\qquad
 \Phi=\Phi_a+c\Phi_h,\qquad
 \partial_r\Phi(1)=0,\qquad W_1(1)=c .
\]
The twist amplitude is $\omega=\omega_a+c\omega_h$. For the coupled auxiliary
problem, Section~\ref{engwk:sec} gives a lower bound for $|\partial_r\Phi_h(1)|$.
In Region III the scalar slope correction precedes the pressure estimate,
and at high angular frequencies we estimate the clamped solution directly.

\section[Pressure projection]{Pressure projection and its regional weights}
\label{engfr:section}

We fix an axial frequency $l\ne0$, let $L=|l|\ge\ell_0$, and write
$w=r^{-s}$, $\Omega=\partial_\theta$, $\nabla_l=(D_{\PlanePoint},il)$ and
$\Delta_l=\Delta_{\PlanePoint}-L^2$. The measure on the disk is $d\PlanePoint=r\,dr\,d\theta$.
For the estimates of the disk pressure and of the multiplication operators, we take $1/2\le s<1$,
while we use the full regional resolvent estimates and the resulting frozen
estimate only at $s=1/2$, the exponent used in the nonlinear argument.
On Cartesian components, we use the norms
\[
 \|u\|_Z=\|w(1,Lr,\Omega)u\|_2,\qquad
 \|F\|_{\ForcingSpace}=\|F_h\|_Z+L\|rwF_3\|_2 .
\]
For tensors, the distinction between horizontal and axial components refers
to the velocity index. In particular, $G$ contracts the derivative indices in $G:D_{\PlanePoint}^2v$ separately for each velocity component.
All constants below may depend on the fixed period and on the cutoff parameters.

\subsection{The disk problem with its natural flux}
For a smooth force $F$, we define the pressure part $P_lF=\nabla_lq$
by the Neumann problem
\begin{equation}\label{engfr:neumann}
 (\nabla_l q,\nabla_l b)=(F,\nabla_l b)\qquad (b\in H^1(D)).
\end{equation}
Since
$\|\nabla_l q\|_2^2=\|D_{\PlanePoint}q\|_2^2+L^2\|q\|_2^2$ and $L>0$, the left-hand side is coercive on $H^1(D)$, and by the Lax--Milgram theorem, there is a unique solution. Let $R=F-\nabla_l q$. Integrating
by parts, we get
\[
 0=(R,\nabla_l b)=-(\operatorname{div}_l R,b)
       +(R_h\cdot n,b)_{\partial D}.
\]
Taking $b$ supported in the interior and then $b$ with arbitrary boundary values, we obtain $\Delta_l q=\operatorname{div}_l F$ and
$\partial_n q=F_h\cdot n$.
Thus, $I-P_l$ keeps the solenoidal part with zero normal component.
The variational equation also makes sense for $F\in \ForcingSpace$. Indeed, by H\"older's inequality with $1/2=1/3+1/6$ and the Sobolev embedding, the axial term satisfies
\[
 |(F_3,ilb)|\le L\|r^{1-s}F_3\|_2\,\|r^{s-1}b\|_2,
 \qquad \|r^{s-1}b\|_2\le\|r^{s-1}\|_3\|b\|_6
 \lesssim_s\|b\|_{H^1(D)} ,
\]
where $r^{s-1}\in L^3(D)$ by $3(1-s)<2$.
Thus, no boundary value of a rough force is needed in \eqref{engfr:neumann}.

\begin{lemma}[Weighted Neumann estimates on the disk]\label{rw15:disk}
Let $b(r)$ be one of $1$, $w$, $rw$ and
$\xi=1+(Lr+R/r)^{-\sigma}$ with $0<\sigma<\min(1/4,1-s)$.
If $\Delta_lq=f+\operatorname{div}_l E$ and $\partial_nq=E_h\cdot n$, then
\begin{align}
 \|bP_l E\|_2&\le C\|bE\|_2, \nonumber\\
 \|b\nabla_l^{j+1}q\|_2
 &\le C\big(\|b\nabla_l^{j-1}f\|_2+\|b\nabla_l^j E\|_2\big),\qquad j=1,2 .
 \label{engfr:weighted}
\end{align}
Here $\nabla_l^j$ is the full array of derivatives of total order $j$, including the mixed derivatives, and $\nabla_l^0 f=f$.
The constants are uniform in $L\ge\ell_0$ and $0<R\le1$.
The estimates hold first for smooth data and then by completion in the
indicated norms. In particular, for $b=rw$ the first estimate defines
a weighted extension even when $E$ is outside $L^2(D)$.
\end{lemma}
\begin{proof}
\emph{Step 1. The estimate on the plane.} On the plane, the corresponding Fourier multipliers of second order have the numerators
$\zeta_i\zeta_j$, $l\zeta_i$ and $l^2$ and the denominator $|\zeta|^2+L^2$.
Let $T_l$ be one of these multipliers with the kernel $K_l$, and let $A_i$ be the annulus
$2^{i-1}<r<2^i$. Off the diagonal the kernel is a function. We claim that
\begin{align*}
 |K_l(\PlanePoint-\PlanePoint')|&\le C\int_0^\infty t^{-2}e^{-c|\PlanePoint-\PlanePoint'|^2/t}\,dt
             \le C|\PlanePoint-\PlanePoint'|^{-2},\\
 \|\mathbf1_{A_i} bT_l b^{-1}\mathbf1_{A_j}\|_{2\to2}
 &\le C\,2^{-(1-a)|i-j|}\quad(|i-j|\ge2),
 \qquad a=\sup|r(\log b)'|<1 .
\end{align*}
Indeed, the first bound follows from $(|\zeta|^2+L^2)^{-1}=\int_0^\infty e^{-t(|\zeta|^2+L^2)}\,dt$ and the Gaussian bounds for the derivatives of the heat kernel, where the integral equals $(c|\PlanePoint-\PlanePoint'|^2)^{-1}$ by the substitution $t\mapsto1/t$. For $i\ge j+2$, the distance between $A_i$ and $A_j$ is comparable to $2^i$. Bounding the operator norm of the block by its Hilbert--Schmidt norm, we obtain
\[
 |A_i|^{1/2}|A_j|^{1/2}\sup_{A_i\times A_j}|K_l(\PlanePoint-\PlanePoint')|
 \lesssim 2^{i+j}2^{-2i}=2^{-(i-j)} .
\]
By symmetry, the same bound holds for $j\ge i+2$. Since
$b(r)/b(t)\le\exp(a|\log(r/t)|)$, the conjugation by $b$ gives at most a factor
$C2^{a|i-j|}$. For $|i-j|\le1$, the weights are comparable on the
two annuli, and $\|T_l\|_{2\to2}\le1$ by Plancherel's theorem. Therefore, for
$u_j=\|\mathbf1_{A_j}bf\|_2$, we have
\[
 \|\mathbf1_{A_i} b T_lf\|_2
 \lesssim\sum_j2^{-(1-a)|i-j|}u_j,\qquad
 \|bT_lf\|_2\lesssim\Big(\sum_k2^{-(1-a)|k|}\Big)\|bf\|_2 ,
\]
where the second bound follows from the first by Young's inequality for discrete convolutions. For the three power weights, $a=0,s,1-s$, respectively. For $b=\xi$, put $Q=Lr+R/r$. Then
\[
 \left|r(\log\xi)'\right|
 =\sigma\frac{Q^{-\sigma}}{1+Q^{-\sigma}}
        \frac{|Lr-R/r|}{Q}\le\sigma<1 .
\]
The derivatives
commute with the plane operators before the multiplication by the weight.

\emph{Step 2. The interior data.} Choose $\chi=1$ on $B_{1/4}$, supported in $B_{1/3}$, and $\psi=1$ on $B_{1/2}$, supported in $B_{3/4}$. Extend $(\chi f,\chi E)$ by zero and set
\[
 q_i=(\Delta_{\mathbb R^2}-L^2)^{-1}
          [\chi f+\operatorname{div}_l(\chi E)],\qquad q_o=q-\psi q_i .
\]
For $j=1,2$ write $M_j=\|b\nabla_l^{j-1}f\|_2+\|b\nabla_l^j E\|_2$.
In the projection estimate take $f=0$, $j=0$ and $M_0=\|bE\|_2$.
Each lower derivative produced by the cutoffs is controlled by
$L\|b\nabla_l^m E\|_2\le\|b\nabla_l^{m+1}E\|_2$ and the analogous inequality for $f$. Thus Step~1 gives
\[
 \|b\nabla_l^{j+1}q_i\|_2+\|b\nabla_l^{j+1}(\psi q_i)\|_2
 \lesssim_{\ell_0}M_j .
\]
The remainder has natural flux and satisfies
\begin{align*}
 \Delta_l q_o&=f_o+\operatorname{div}_l E_o,\qquad
 \partial_nq_o=(E_o)_h\cdot n,\qquad E_o=(1-\chi)E,\\
 f_o&=(1-\chi)f-C_i,\qquad
 C_i=2D_{\PlanePoint}\psi\cdot D_{\PlanePoint}q_i+(\Delta_{\PlanePoint}\psi)q_i .
\end{align*}
On the support of the cutoff derivatives $b\asymp1$. Consequently
\[
 \|\nabla_l^{j-1} f_o\|_2+\|\nabla_l^j E_o\|_2
       \lesssim_{\ell_0}M_j \quad (j=1,2),\qquad
 L^{-1}\|C_i\|_2+\|E_o\|_2\lesssim_{\ell_0}M_0\quad (f=0).
\]
In particular, the cutoff produces an ordinary source even for a pure divergence datum.

\emph{Step 3. The exterior data.} Suppress the subscript $o$. The two boundary integrals cancel since $\partial_nq=E_h\cdot n$. Hence
\[
 \|\nabla_l q\|_2^2=\Re\big[(E,\nabla_lq)-(f,q)\big]
 \le\big(\|E\|_2+L^{-1}\|f\|_2\big)\|\nabla_lq\|_2 ,
\]
and therefore
$\|\nabla_l q\|_2\le\|E\|_2+L^{-1}\|f\|_2$.
Let $N_1=\|f\|_2+\|\nabla_l E\|_2$ and
$N_2=\|\nabla_l f\|_2+\|\nabla_l^2 E\|_2$.
Since $\Delta_{\PlanePoint}q=f+\operatorname{div}_l E+L^2q$, by the $H^2$ Neumann estimate on the
disk and the trace inequality for $E$, we have
\begin{align*}
 L\|\nabla_lq\|_2&\lesssim N_1,\\
 \|D_{\PlanePoint}^2q\|_2
 &\lesssim \|f+\operatorname{div}_l E\|_2+L^2\|q\|_2
       +\|E\cdot n\|_{H^{1/2}(\partial D)}+\|q\|_2
 \lesssim_{\ell_0} N_1 .
\end{align*}
Here $E\cdot n$ denotes the horizontal normal component. For the third derivatives, by the $H^3$ estimate of Appendix~\ref{engaux:sec}, we have
\begin{align*}
 L\|\nabla_l^2q\|_2&\lesssim LN_1\lesssim N_2,\\
 \|D_{\PlanePoint}\Delta_{\PlanePoint}q\|_2
 &\le \|D_{\PlanePoint}(f+\operatorname{div}_l E)\|_2+L^2\|D_{\PlanePoint} q\|_2
 \lesssim N_2,\\
 \|E\cdot n\|_{H^{3/2}(\partial D)}+\|q\|_2
 &\lesssim \|E\|_{H^2(D)}+\|q\|_2\lesssim_{\ell_0} N_2 .
\end{align*}
Therefore, all third derivatives in $\nabla_l^3q$ are bounded by $CN_2$.

\emph{Step 4. The weight near the axis.} Near the
axis, the exterior solution satisfies $\Delta_{\PlanePoint}q=L^2q$, so that every component
$u$ of the derivatives in \eqref{engfr:weighted} satisfies $\Delta_{\PlanePoint}u=L^2u$ and
\[
 \Delta_{\PlanePoint}|u|^2=2|D_{\PlanePoint}u|^2+2L^2|u|^2\ge0 .
\]
By the mean-value inequality on a fixed interior disk and $\int_D b^2\,d\PlanePoint\le C$, we obtain the weighted bound. For the weight $\xi$, we use $\xi\le1+(\ell_0r)^{-\sigma}$.
This completes the proof of \eqref{engfr:weighted}, including the boundary terms.
\end{proof}

\begin{lemma}[Projection with weak axial data]\label{rw15:weak}
Let $P_l$ be defined by \eqref{engfr:neumann}. Then
\begin{equation}\label{engfr:plain}
 \|P_lF\|_Z\le C\|F\|_{\ForcingSpace} .
\end{equation}
\end{lemma}
\begin{proof}
\emph{Step 1. The case $F_3=0$.} Let
$J_0\PlanePoint=\PlanePoint^\perp$ on the horizontal plane and $J_0 e_3=0$. Applying $\Omega$ to the pressure equation, we get
\begin{align*}
 \Delta_l(\Omega q)&=\operatorname{div}_l((\Omega-J_0)F),\\
 \partial_r(\Omega q)|_{r=1}
 &=\Omega(e_r\cdot F)=e_r\cdot (\Omega-J_0)F,\\
 \Omega\nabla_lq&=\nabla_l\Omega q+J_0\nabla_lq .
\end{align*}
By Lemma~\ref{rw15:disk} with $b=w$ and $b=rw$, the three
terms of $\|P_lF\|_Z$ are bounded by $C\|F_h\|_Z$.

\emph{Step 2. The case $F_h=0$.} In this case,
$\Delta_lq=ilF_3$ and $\partial_rq(1)=0$. Let $g=\nabla_lq$.
Since $|\Omega g|\le r|D_{\PlanePoint}g|$, by Lemma~\ref{rw15:disk} with $b=rw$, we have
\[
 \|w\Omega g\|_2+L\|rwg\|_2
 \lesssim \|rw\nabla_l^2 q\|_2\lesssim L\|rwF_3\|_2 .
\]
To bound $\|wg\|_2$, we use
\begin{equation}\label{engfr:hardy}
 \|wg\|_2\le C_s\big(\|rwD_{\PlanePoint}g\|_2+\|g\|_{L^2(1/2<r<1)}\big).
\end{equation}
Indeed, let $\zeta$ be a radial cutoff equal to one on $r\le1/2$ and to zero near
the wall. Since $r^{2-2s}\to0$ at the axis, integrating by parts in $r$, we get
\[
 (1-s)\|w\zeta g\|_2^2
=-\Re\int_D r^{1-2s}\partial_r(\zeta g)\overline{\zeta g}\,d\PlanePoint\le\|w\zeta g\|_2\|rw\partial_r(\zeta g)\|_2 ,
\]
and $\zeta'$ is supported in a fixed annulus.
On the annulus $1/2<r<1$, the last term in \eqref{engfr:hardy} is bounded by $C_{\ell_0}\|Lrw g\|_2$.
For general $F\in\ForcingSpace$, first cut off radially away from the axis
and the wall, then truncate the angular series and smooth in $r$.
These approximants converge in $\ForcingSpace$ since the only derivative
in that norm is angular. Their pressures converge in $H^1(D)$ by
\eqref{engfr:neumann}, identifying the limit in \eqref{engfr:plain}.
\end{proof}

\begin{lemma}[Pressure from a prescribed wall flux]\label{rw15:wall}
If $\Delta_l q_d=0$ in $D$ and $\partial_n q_d=d$ on $\partial D$, then
\[
 \|\nabla_l q_d\|_Z\lesssim\|d\|_{H_l^{1/2}(\partial D)},\qquad
 \|d\|_{H_l^{1/2}}^2\asymp\sum_n(1+|n|+L)|d_n|^2 .
\]
For a smooth no-slip solenoidal velocity $v$, the flux
$(\Delta_l v)_h\cdot n$ at the wall equals $i\Delta_l\Phi$.
\end{lemma}
\begin{proof}
\emph{Step 1. The lift.} For a single coefficient $d_ne^{in\theta}$, let $p=1+|n|+L$ and
$v_r=d_n\psi(p(1-r))/r$, where $\psi$ is smooth, $\psi(0)=1$ and $\psi(t)=0$ for $t\ge1/8$, and let
\[
 (v_\theta,v_3)=(in/r,il)\,
       \frac{(rv_r)'/r}{n^2/r^2+L^2}.
\]
Let $D_p=n^2/r^2+L^2$. On the support of the lift, we have
$r\ge7/8$ and $\sqrt{D_p}\asymp_{\ell_0}p$. Therefore, the tangential
components satisfy
\begin{align*}
 \tfrac{in}{r}v_\theta+ilv_3&=-r^{-1}(rv_r)',&
 (|v_\theta|^2+|v_3|^2)^{1/2}
   &=\frac{|(rv_r)'|}{r\sqrt{D_p}}\lesssim_{\ell_0}|d_n|,
\end{align*}
where we used $|(rv_r)'|=p|d_n||\psi'(p(1-r))|\lesssim p|d_n|$. In particular, $\operatorname{div}_lv=0$ and $v_r(1)=d_n$. The two horizontal
Cartesian polarizations have the angular orders $n\pm1$. Since
$1+|n\pm1|+Lr\lesssim p$ on the wall band, we have
\[
 \|v\|_{\ForcingSpace}^2\lesssim_{\ell_0} p^2 |d_n|^2
           \int_{1-1/(8p)}^1r^{1-2s}\,dr\lesssim_{\ell_0}p|d_n|^2 .
\]

\emph{Step 2. The sum over $n$.} By the divergence theorem, we have
$(v,\nabla_l b)=(d_n e^{in\theta},b)_{\partial D}$ for every $b\in H^1(D)$, so that
$P_lv=\nabla_l q_{d_n}$. In each circular polarization, distinct values of $n$
remain orthogonal after the fixed angular shift. By Lemma~\ref{rw15:weak}
and Parseval's identity, we obtain
\[
 \|\nabla_l q_d\|_Z^2\lesssim_{\ell_0}
       \sum_{n\in\mathbb Z}(1+|n|+L)|d_n|^2 .
\]
Finally, by $\Delta_{\PlanePoint}(\PlanePoint\cdot v_h)=\PlanePoint\cdot\Delta_{\PlanePoint}v_h+2\operatorname{div}_{\PlanePoint}v_h$, we have
$i\Delta_l\Phi=\PlanePoint\cdot\Delta_lv_h+2\operatorname{div}_{\PlanePoint}v_h$.
At $r=1$, we have $\PlanePoint=n_{\partial D}$ and
$\operatorname{div}_{\PlanePoint}v_h=-ilv_3=0$. This proves the identity for the flux.
\end{proof}

\subsection{The mixed projection}
Let $\mathcal B_E$ denote the regional rough norm with $E=\ForcingSpace$ or $E=Z$.
In Regions I and IV, we use the norm $E$ itself, and in II, we only apply the wall multiplier $\rho$ before taking this norm. In III and V, the rough norm is
$\|(1-\chi)T_\rho F\|_E+\|\chi F\|_{E,M}$. Here $T_\rho$ multiplies each Cartesian Fourier coefficient of order $j$ by $\rho_j(r)$.
For the second term we first form each weighted Cartesian entry in $E$, then apply the local Fourier multiplier $M$ in the rescaled radial variable.
To keep the constants uniform as the critical radius shrinks, we specify the radial coordinate and its Jacobian in each region.
Let $t_0=\nu/L$, $R^2=\Re\lambda$ and $p_n=(n^2+L^2)^{1/2}$.
In III, we set $y=(r^2-R^2)/R^2$, $a=R$, $K=(1+n^2+L^2R^2)^{1/2}$ and
$q=p_n$. In V, we set $d=1-R^2$, $y=(r^2-R^2)/d$, $a=d$,
$q=p_n+d^{-1}$ and $K=dq$. On the slightly enlarged support of the cutoff, we have
$r\asymp R$, $dr/dy\asymp a$, $r\,dr\asymp Ra\,dy$ and
$K/a\gtrsim(1+|n|+LR)/R$. In this coordinate, the one-sided symbol is
\[
 m(\eta)=K\left(K^2+\min(D_*,(\operatorname{sgn}(l)\eta)_+)^2\right)^{-1/2},
\]
with $D_*=(R^4/t_0)^{1/3}$ in III and $D_*=d/t_0^{1/3}$ in V.
In each region $\chi$ is a fixed smooth function of $y$, common to
all angular orders, equal to one near zero. Its support admits a fixed
enlargement in $y$ on which $r\asymp R$ and $1-r\gtrsim 1$ in III
or $1-r\gtrsim d$ in V. The local
Fourier norm of a scalar entry $g$ is, up to a uniform constant,
\[
 \|g\|_M=(Ra)^{1/2}\|m\,\widehat{g(r(\cdot))}\|_{L^2_\eta},
 \qquad
 \widehat h(\eta)=(2\pi)^{-1/2}\int_{\mathbb R}e^{-iy\eta}h(y)\,dy ,
\]
with zero extension outside the patch. The clipped positive part in $m$ is $1$-Lipschitz. Hence
\[
 \frac{m(\eta)}{m(\eta-h)}\le1+\frac{|h|}{K},\qquad
 \|\psi g\|_M\lesssim
 \|(1+|h|/K)\widehat\psi(h)\|_{L^1_h}\|g\|_M .
\]
This applies uniformly to smooth localized coefficients with bounded
derivatives through order three, since $K\gtrsim1$. In particular,
for $P_r=1+|n|+Lr$, the factors $wP_r/(w(R)P_R)$ and $rw/(Rw(R))$
and their reciprocals have this property after localization.
On a polar mode, the horizontal weights are equivalent to $w(1+|n|+Lr)$. Indeed, both Cartesian spins occur at $n\pm1$, and the strictly positive
base weight controls the finitely many small orders. For $|j-n|\le2$,
$p_j\asymp_{\ell_0}p_n$, and likewise for $q$ and $K$. Thus the symbols
$m$ are comparable at each frequency by the common cap, and the wall
weights $\rho$ below are comparable by their positive powers of $q$
before truncation.

\begin{lemma}[Radial primitive with its natural flux]\label{rw15:flux}
Let the polar force be $F=B+\partial_r A$, where $A$ is supported away from
the axis and has zero wall trace. Then
\begin{equation}\label{engfr:flux}
 P_l F=\nabla_l A_r+
 P_l\big[B+(in A_\theta/r+il A_3,\,-inA_r/r,\,-ilA_r-A_3/r)\big].
\end{equation}
\end{lemma}
\begin{proof}
Let $T$ be the vector in parentheses in \eqref{engfr:flux}, and let
$E=\partial_r A-\nabla_l A_r-T$. Since the polar frame does not depend on $r$ and $\nabla_lA_r=(A_r',inA_r/r,ilA_r)$, we have
\begin{align*}
 E_r&=-inA_\theta/r-ilA_3,&
 E_\theta&=A_\theta',&
 E_3&=A_3'+A_3/r,\\
 r\operatorname{div}_l E
 &= (rE_r)'+in E_\theta+ilrE_3\\
 &=-in A_\theta'-il(rA_3)'+in A_\theta'+il(rA_3)'=0 .
\end{align*}
Since $E_r(1)=0$ and $A$ is supported away from the axis, by the divergence theorem, we get
$(E,\nabla_l b)=0$ for all $b\in H^1(D)$, and therefore $P_lE=0$. Since
$P_l\nabla_l A_r=\nabla_l A_r$ by \eqref{engfr:neumann}, this proves \eqref{engfr:flux}.
\end{proof}

\begin{lemma}[Pressure projection in the regional rough norms]\label{rw15:mixed}
For each of the Regions I--V, with the regional multipliers specified above, we have
\begin{equation}\label{engfr:mixed}
              \mathcal B_Z(P_lF)\le C\,\mathcal B_{\ForcingSpace}(F).
\end{equation}
The constant is independent of $n$, $l$, $\nu$ and $\lambda$. For the harmonic lift of prescribed wall data $d$, we also have
$\mathcal B_Z(\nabla_l q_d)\lesssim\|d\|_{H_l^{1/2}(\partial D)}$.
\end{lemma}
\begin{proof}
\emph{Step 1. The wall layer.} In Regions I and IV, the estimate follows from Lemma~\ref{rw15:weak}. Let $\WallDistance=1-r$ and
$E=\{\rho<1\}$. In III and V, we have
$\rho=\min(1,(q/t_0)^{1/4}(\WallDistance+\sqrt{t_0q}))$.
If $t_0q^3\ge1$, the layer is empty, since $(q/t_0)^{1/4}\sqrt{t_0q}=(t_0q^3)^{1/4}\ge1$. If $t_0q^3<1$, we have
\begin{align*}
 |E|&\le (t_0/q)^{1/4}=q^{-1}(t_0q^3)^{1/4}\le q^{-1},\\
 \int_E\rho^{-2}\,dr
 &\le (t_0/q)^{1/2}\int_0^\infty (\WallDistance+\sqrt{t_0q})^{-2}\,d\WallDistance=q^{-1}.
\end{align*}
In II, let $q=p_n$ and $u=t_0q^2$, so that
$\rho=\min(1,u^{(1-s)/4}(1+\WallDistance/\sqrt{t_0}))$.
If $u<1$, by $\sqrt{t_0}=q^{-1}u^{1/2}$, we have
\begin{align*}
 |E|&\le\sqrt{t_0}u^{-(1-s)/4}=q^{-1}u^{(1+s)/4}\le q^{-1},\\
 \int_E\rho^{-2}\,dr
 &\le\sqrt{t_0}u^{-(1-s)/2}\int_0^\infty (1+z)^{-2}\,dz
 =q^{-1}u^{s/2}\le q^{-1}.
\end{align*}
If $u\ge1$, the layer is empty.
For small $\nu_0$, these layers lie in $r>7/8$, uniformly. Let
$I=[1-h,1]$ with $h=\min(1/4,q^{-1})\asymp_{\ell_0}q^{-1}$.

\emph{Step 2. The part near the wall.} Let $F_o=(1-\chi)F$, with $\chi=0$ in II, let $G=\rho F_o$ and
$D=(1-\rho)F_o$, and let $b_h$ be a smooth bump function supported
in $I$ with $\int b_h\,dr=1$ and $\|b_h\|_2\lesssim h^{-1/2}$. We set
$B=b_h\int_I D\,dr$, $A(r)=\int_{1-h}^r(D-B)\,dr$ on $I$ and
$A=0$ elsewhere. Then
\begin{align*}
 A(1-h)&=0,\qquad A(1)=\int_I(D-B)\,dr=0,\qquad F_o=G+B+\partial_r A,\\
 \|D\|_1&\le\Big(\int_{\rho<1}\rho^{-2}dr\Big)^{1/2}\|G\|_{L^2(I)}
 \lesssim q^{-1/2}\|G\|_{L^2(I)},\qquad
 \|B\|_2+q\|A\|_2\lesssim\|G\|_{L^2(I)} .
\end{align*}
These inequalities hold componentwise with measure $dr$ on $I$.
Here the bound for $\|D\|_1$ follows from the Cauchy--Schwarz inequality, since $D=0$ if $\rho=1$ and $|D|\le|G|/\rho$. The bounds for $B$ and $A$ follow from $\|B\|_2\le\|b_h\|_2\|D\|_1$ and $\|A\|_2\le h^{1/2}\|A\|_\infty\lesssim h^{1/2}\|D\|_1$, since $\|b_h\|_1\le h^{1/2}\|b_h\|_2\lesssim1$ and $h\asymp q^{-1}$.

We apply Lemma~\ref{rw15:flux} to $F_o=G+B+\partial_rA$. Since $q\gtrsim1+|n|+L$, the ordinary $\ForcingSpace$ norm of the bracket
and the ordinary $Z$ norms of the tangential derivatives of $A_r$
are bounded by $C\|G\|_{\ForcingSpace}$. In particular, the horizontal component containing $ilA_3$ is bounded by $C L\|G_3\|_{L^2(I)}\lesssim\|G\|_{\ForcingSpace}$ since $r\asymp1$ on $I$. For the weighted radial derivative $A_r'=D_r-B_r$, we use that the norm of $\rho D_r$ is at most that of $G_r$, and that $\rho\gtrsim1$ on $\operatorname{supp}\chi$. Indeed,
in III, the critical cutoff is supported away from the wall, and in V, we have $1-r\gtrsim d$ on its support and $(q/t_0)^{1/4}d\gtrsim(d/t_0^{1/3})^{3/4}\ge1$.
For the bracket and for $G$, we use \eqref{engfr:plain}.

\emph{Step 3. The critical part.} Let $f=\chi F$, extended by zero, and let $v=(K^2-\partial_y^2)^{-1}f$ on the line. In $L^2(dy)$ we have $K^2\|v\|+K\|v_y\|\le C\|m\widehat f\|_2$, since
\[
 \frac{K^2+K|\eta|}{K^2+\eta^2}
 \le \frac{\sqrt2 K}{(K^2+\eta^2)^{1/2}}\le \sqrt2\,m(\eta).
\]
Let $\zeta$ be a slightly larger cutoff equal to one on
$\operatorname{supp}\chi$, and let
\[
A=-\zeta(dr/dy)v_y,\qquad
B=\zeta K^2v+\partial_r(\zeta\,dr/dy)v_y .
\]
Since $\partial_r=(dy/dr)\partial_y$ and $\zeta f=f$, we have $f=B+\partial_rA$ and $\|B\|+(K/a)\|A\|\lesssim\|m\widehat f\|_2$.
Divided by their constant scale factors, the Jacobian and its reciprocal have uniformly bounded $y$-derivatives on the support of the cutoff. Let $P=1+|n|+LR$. Since $K/a\gtrsim P/R$, we have
$PL\|A_3\|\lesssim LR\|m\widehat f_3\|_2$, even when $LR\to0$.
On the support of the cutoff, the weight is $wP$ for a horizontal component and $wLR$ for an axial component. Therefore, in the local radial
$L^2$ norm $\|\cdot\|$, we have
\begin{align*}
 w(R)P\,\|(n/r)A_\theta\|
 &\lesssim w(R)P(K/a)\|A_\theta\|,\\
 w(R)P\,\|(n/r,l)A_r\|
 &\lesssim w(R)P(K/a)\|A_r\|,\\
 w(R)LR\,\|A_3/r\|
 &\lesssim w(R)LR(K/a)\|A_3\|.
\end{align*}
Thus, the axial term $ilA_r$ is bounded even with the full
weight of $Z$. By the bound for $(K/a)\|A\|$, each right-hand side is bounded by the corresponding weighted component of the force.
Only the radial entry $A_r'=\chi F_r-B_r$ requires the rough norm.
Indeed, put $P_r=1+|n|+Lr$. Since $P_r\asymp P$ on the enlarged patch, we have
\begin{align*}
 \|(1-\chi)\rho wP_r A_r'\|_2
 &\lesssim \|(1-\chi)\rho wP_r F_r\|_2+\|wP_r B_r\|_2,\\
 \|\chi wP_r A_r'\|_M
 &\lesssim \|\chi wP_r F_r\|_M+\|wP_r B_r\|_2,\\
 \|wP_r B_r\|_2
 &\lesssim (Ra)^{1/2}w(R)P\|m\widehat f_r\|_2
 \lesssim \|\chi wP_r F_r\|_M .
\end{align*}
The last inequality uses the smooth localized reciprocal of $wP_r/(w(R)P)$.
Applying Lemma~\ref{rw15:weak} to the remaining ordinary force and summing the squares over the angular modes, we obtain \eqref{engfr:mixed}. The maps extend
from smooth data by completion. The estimate for the harmonic lift follows from Lemma~\ref{rw15:wall} and $\mathcal B_Z(u)\lesssim\|u\|_Z$.
\end{proof}

\section[Velocity reconstruction]{From radial observations to the physical velocity}
\label{engrec:section}
We fix $l\ne0$, $L=|l|\ge\ell_0$ and $1/2\le s<1$. For a single
mode, we write the velocity as
\[
 e^{i(n\theta+lz)}\big(v_r(r)e_r(\theta)+v_\theta(r)e_\theta(\theta)
                      +v_3(r)e_3\big).
\]
Since $e_r=(\cos\theta,\sin\theta)$ and
$e_\theta=(-\sin\theta,\cos\theta)$, the two horizontal Cartesian
combinations of this field are
\[
 v_x\pm i v_y=e^{i((n\pm1)\theta+lz)}(v_r\pm i v_\theta).
\]
We call $v_r\pm i v_\theta$ the two spin amplitudes. The axial
component keeps the order $n$. The reflection $\theta\mapsto-\theta$ changes
$(v_r,v_\theta,v_3)$ into $(v_r,-v_\theta,v_3)$
and $n$ into $-n$, so that it suffices to consider $n\ge0$.

Since $\partial_{\PlanePoint_1}\pm i\partial_{\PlanePoint_2}=e^{\pm i\theta}(\partial_r\pm ir^{-1}\partial_\theta)$, a scalar amplitude $h(r)e^{i(j\theta+lz)}$ satisfies
\[
 (\partial_{\PlanePoint_1}\pm i\partial_{\PlanePoint_2})
        \big(h(r)e^{i(j\theta+lz)}\big)
 =e^{i((j\pm1)\theta+lz)}(h'\mp jh/r).
\]
Applying this identity twice and using $\Delta_{\PlanePoint}=(\partial_{\PlanePoint_1}+i\partial_{\PlanePoint_2})(\partial_{\PlanePoint_1}-i\partial_{\PlanePoint_2})$, we see that $\Delta_l$ acts on a scalar of order $j$ as
$\Delta_{j,l}=\partial_r^2+r^{-1}\partial_r-j^2/r^2-L^2$.
For the polar mode of order $n$, we set
\[
 \begin{gathered}
 k^2=(n/r)^2+L^2,\qquad \kappa=rk,\qquad
 D_k=(\partial_r,k),\qquad D_-=\partial_r-n/r,\\
 T=\Delta_{n,l}-2L^2r\kappa^{-2}\partial_r,\qquad
 S=\Delta_{n,l}+2L^2r\kappa^{-2}\partial_r .
 \end{gathered}
\]
Here $n/r$ and $L$ are the angular and the axial frequencies at the radius $r$. We use the norms
$\|h\|_s^2=\int_0^1 |h|^2 r^{1-2s}\,dr$ and $\|h\|_*=\|h\|_0$.
The scalar rough norm $B$ is
$\|\rho(1-\chi)\cdot\|_s+\|w\chi\,\cdot\|_M$, with $w=r^{-s}$,
where $\chi=0$ in the regions without a critical-layer multiplier.
The $M$ norm includes the area factor from $r\,dr$, as specified in
Section~\ref{engfr:section}. On the support of $\chi$, the multiplication by
$(r/R)^{\pm s}$ in Region III and by $r^{\pm s}$ in Region V is bounded in the local Fourier norm. Thus, in $\|w\chi\,\cdot\|_M$, the weight $w$ is equivalent to $R^{-s}$ in III and to $1$ in V. We denote the corresponding norm for velocity fields by $\mathcal B_{\ForcingSpace}$. For each shifted order $j=n\pm1$, the regularized frequency $1+|j|+L$ lies between $(1+n+L)/2$ and $2(1+n+L)$. However, we keep the exact order $j$ in the singular coefficient $j^2/r^2$.

\subsection{Velocity and forcing identities}
\begin{lemma}[Solenoidal reconstruction and the no-slip condition]\label{rw06:sol}
Let $v$ be a regular solenoidal velocity in the polar mode $(n,l)$.
For $n\ge1$, set
\[
 \Phi=-irv_r,\quad W=T\Phi,\quad
 \omega=(lr v_\theta-nv_3)/\kappa^2,\quad
 a=\Phi/r,\quad f=v_\theta-iv_r .
\]
The velocity components satisfy
\begin{align}
 v_r&=ia,\quad v_\theta=-n\Phi'/\kappa^2+lr\omega=f-a,\quad
 v_3=-lr\Phi'/\kappa^2-n\omega, \nonumber\\
 l v_3&=-a'+(n-1)a/r-nf/r .                       \label{engrec:velocity}
\end{align}
Up to constant phases, the spin of order $n+1$ is $f$ and the spin of order $n-1$ is $f-2a$. The three no-slip conditions are equivalent to
$\Phi(1)=\Phi'(1)=\omega(1)=0$, and also to
$\Phi(1)=\Phi'(1)=f(1)=0$.
\end{lemma}
\begin{proof}
\emph{Step 1. The reconstruction.} The divergence equation is
\[
 (rv_r)'+in v_\theta+ilr v_3=0 .
\]
Since $rv_r=i\Phi$, we have $nv_\theta+lrv_3=-\Phi'$. Together with the definition of $\omega$, this gives
\[
 M\binom{v_\theta}{v_3}=\binom{-\Phi'}{\kappa^2\omega},\qquad
 M=\begin{pmatrix}n&lr\\lr&-n\end{pmatrix}.
\]
Since $M^{\mathsf T}M=M^2=\kappa^2 I$, multiplying by $M/\kappa^2$, we get
the first line of \eqref{engrec:velocity}, where $v_r=i\Phi/r=ia$. By $|M\zeta|=\kappa|\zeta|$ for $\zeta\in\mathbb C^2$, we also have
\[
 |v_r|^2+|v_\theta|^2+|v_3|^2
 =|\Phi/r|^2+|\Phi'/\kappa|^2+|\kappa\omega|^2 .
\]
By $\Phi=ra$ and $v_\theta=f-a$, we get
$lr v_3=-(ra)'-n(f-a)$. Dividing by $r$, we obtain the second line of \eqref{engrec:velocity}. Since $v_r\pm iv_\theta=ia\pm i(f-a)$, the Cartesian components satisfy
\[
 v_x+i v_y=i e^{i((n+1)\theta+lz)}f,\qquad
 v_x-i v_y=-i e^{i((n-1)\theta+lz)}(f-2a).
\]

\emph{Step 2. The no-slip condition.} At the wall, $v_r(1)=0$ is equivalent to $\Phi(1)=a(1)=0$. Since $\det M(1)=-\kappa(1)^2\ne0$,
the condition $(v_\theta,v_3)(1)=0$ is equivalent to $(\Phi',\omega)(1)=0$.
If $a(1)=\Phi'(1)=0$, then $f(1)=v_\theta(1)=l\omega(1)$. Since $l\ne0$, this gives the second formulation.
\end{proof}

\begin{lemma}[Physical forces in the radial equations]\label{rw06:forces}
Let $F$ be an external polar force of order $n\ge1$, let
$P_lF=\nabla_l p_F$ be its natural pressure part, and let
\begin{align}
 A&=nF_\theta+lrF_3,\quad b=r^{-1}-2L^2r/\kappa^2,\quad
 g=A'+bA-ir k^2F_r,\nonumber\\
 H_F&=F_\theta-iF_r+iD_-p_F,\qquad
 \chi_F=(lrF_\theta-nF_3)/\kappa^2 .                  \label{engrec:data}
\end{align}
The forces in the poloidal and horizontal spin equations are $-g$ and $H_F$,
respectively. With $C_F=(rF_\theta)'/r-inF_r/r$, we have
\begin{equation}\label{engrec:curl}
 g=nC_F+lr(F_3'-ilF_r)+\frac{2nl}{\kappa^2}(nF_3-lrF_\theta).
\end{equation}
Both $g$ and $\chi_F$ vanish on gradients, and in each regional rough norm, we have
\[
 B(A)+B((bA-ir k^2F_r)/k)+B(\kappa H_F)\le C\mathcal B_{\ForcingSpace}(F).
\]
For sufficiently regular $F$, let $D_1=\|w\nabla_l F\|_{2,n}$ and
$D_2=\|\nabla_l^2F\|_{2,n}$, where the subscript $n$ groups the Cartesian spins. Then
\begin{align}
 \|g/\kappa\|_s+\|D_k H_F\|_s&\lesssim D_1,\nonumber\\
 \|g'/\kappa\|_*+\|g/r\|_*+
 \|(H_F'',kH_F',k^2H_F)\|_*&\lesssim D_2,\label{engrec:strong}\\
 \|g\|_s+\|\kappa D_kH_F\|_s&\lesssim\|\nabla_lF\|_{Z,n}.\label{engrec:strongZ}
\end{align}
\end{lemma}
\begin{proof}
\emph{Step 1. The identities.} Let $f_{\mathrm{sol}}=F-\nabla_l p_F$. Its horizontal spin is
\[
 (f_{\mathrm{sol}})_\theta-i(f_{\mathrm{sol}})_r=F_\theta-iF_r+i(p_F'-np_F/r)=H_F .
\]
For a gradient $G=(p',inp/r,ilp)$, we have
\[
 A[G]=i\kappa^2p/r,\qquad
 (\partial_r+b)A[G]=i(\kappa^2/r)p',\qquad
 lrG_\theta-nG_3=0 .
\]
Here the second identity follows from $(\kappa^2/r)'=L^2-n^2/r^2$ and $b\kappa^2/r=n^2/r^2-L^2$. Since $rk^2=\kappa^2/r$, we get $g[G]=i(\kappa^2/r)p'-irk^2p'=0$.
Therefore, $g[F]=g[f_{\mathrm{sol}}]$ and $\chi_F=\chi_{f_{\mathrm{sol}}}$. Since $f_{\mathrm{sol}}$ is solenoidal, we have
$A[f_{\mathrm{sol}}]=-\Phi[f_{\mathrm{sol}}]'$ and $-irk^2(f_{\mathrm{sol}})_r=k^2\Phi[f_{\mathrm{sol}}]$. By $T=\partial_r^2+b\,\partial_r-k^2$, we get $g[f_{\mathrm{sol}}]=-T\Phi[f_{\mathrm{sol}}]$. For a general $F$, we have
\begin{align*}
 g&=n(F_\theta'+F_\theta/r-inF_r/r)
    +lr(F_3'-ilF_r)\\
  &\quad +2lF_3-
     (2L^2r/\kappa^2)(nF_\theta+lrF_3).
\end{align*}
Since $1-L^2r^2/\kappa^2=n^2/\kappa^2$, the last two terms equal $(2nl/\kappa^2)(nF_3-lrF_\theta)$. By $F_\theta'+F_\theta/r=(rF_\theta)'/r$, we obtain \eqref{engrec:curl}.

\emph{Step 2. The rough norm.} The force transformation can be inverted without differentiating $F$.
Put $\alpha=n/\kappa$, $\beta=lr/\kappa$, $X=\kappa F_\theta$,
$Z=lr F_3$ and $J=lr\kappa\chi_F$. Since $\alpha^2+\beta^2=1$,
\[
 \binom{A}{J}
 =\begin{pmatrix}\alpha&1\\ \beta^2&-\alpha\end{pmatrix}
   \binom{X}{Z},\qquad
 X=\alpha A+J,\qquad Z=\beta^2A-\alpha J .
\]
The radial entry is recovered from $(bA-irk^2F_r)/k=(b/k)A-i\kappa F_r$. In particular,
\[
 |A|\le n|F_\theta|+Lr|F_3|,\qquad
 k^{-1}|bA-ir k^2F_r|\le |A|+\kappa|F_r| ,
\]
where we used $|b|=|n^2-L^2r^2|/(r\kappa^2)\le1/r$ and $|bA|/k\le|A|/\kappa\le|A|$ for $\kappa\ge n\ge1$.
For the pressure part of $\kappa H_F$, we use $\mathcal B_Z(P_lF)\lesssim\mathcal B_{\ForcingSpace}(F)$ from Lemma~\ref{rw15:mixed}.
On a slightly larger critical annulus, $\kappa/(n^2+L^2R^2)^{1/2}$, $r/R$ and their reciprocals have
bounded derivatives of every fixed order in the rescaled radial
coordinate. The cutoff multiplier estimate of Section~\ref{engfr:section} applies to the entries of the matrix and its inverse. Thus, on a single mode,
\[
 B(A)+B((bA-irk^2F_r)/k)+B(lr\kappa\chi_F)
       \asymp \mathcal B_{\ForcingSpace}(F).
\]
Here one must keep the factor $lr$ on $F_3$ as $Lr\to0$.

\emph{Step 3. The bound for $g/r$.} Let
$c_3=2n^2l/\kappa^2$ and $c_\theta=-2nL^2r/\kappa^2$, so that the last term in~\eqref{engrec:curl} is $c_3F_3+c_\theta F_\theta$.
Dividing~\eqref{engrec:curl} by $r$, we get
\[
 \frac gr=\frac{n}{r}C_F+l(F_3'-il F_r)
       +\frac{2nl}{\kappa^2}\frac{n}{r}F_3
       -\frac{2nL^2}{\kappa^2}F_\theta .
\]
On a scalar of order $n$, $n/r$ is the modulus of the multiplier of the angular gradient
$r^{-1}\partial_\theta$. Since $n/\kappa^2\le1$, the
first and third terms are bounded by the angular gradients of $C_F$
and $L F_3$, respectively. The other terms are bounded by $L|F_3'|$ and $L^2|F|$.

\emph{Step 4. The bound for $g'/\kappa$.} Differentiating~\eqref{engrec:curl}, we get
\[
 \frac{g'}{\kappa}=\frac n\kappa C_F'+\frac{lr}{\kappa}(F_3'-ilF_r)'
 +\frac l\kappa(F_3'-ilF_r)+\frac{c_3}{\kappa}F_3'+\frac{c_\theta}{\kappa}F_\theta'
 +\frac{c_3'}{\kappa}F_3+\frac{c_\theta'}{\kappa}F_\theta .
\]
Since $(\kappa^2)'=2L^2r$, $n\ge1$ and $n,Lr\le\kappa$, the derivatives of the coefficients
satisfy
\[
 \frac{|c_3'|}{\kappa}
 =\frac{4n^2 L^2(Lr)}{\kappa^5}\le4L^2,\qquad
 \frac{|c_\theta'|}{\kappa}
 =\frac{2n L^2|n^2-L^2r^2|}{\kappa^5}\le2L^2 .
\]
In the first two terms of $g'/\kappa$, the multipliers $n/\kappa$
and $lr/\kappa$ have modulus at most one. The coefficients of
$(l/\kappa)(F_3'-ilF_r)$, $(c_3/\kappa)F'_3$ and
$(c_\theta/\kappa)F'_\theta$ have modulus at most
$2L$. This gives the bound for $g'/\kappa$ in~\eqref{engrec:strong}.

\emph{Step 5. The spin force.} For the scalar $h=H_F$ of angular order $m=n+1$, let
$h_1=h'/r$ and $h_2=h/r^2$. The $\theta\theta$ and $r\theta$ entries of the
horizontal Hessian of $h(r)e^{im\theta}$ are $A_1=h_1-m^2h_2$ and $iB_1=im(h_1-h_2)$, respectively. Therefore,
\[
 (m^2-1)h_1=m B_1-A_1,\qquad
 (m^2-1)h_2=m^{-1}B_1-A_1 .
\]
Since $m\ge2$, we have $m^2-1\ge3m^2/4$ and $m|h_1|+m^2|h_2|\lesssim |A_1|+|B_1|$. The terms $L^2h$ and $Lh'$ are the axial and
the mixed derivatives.
Let $G=F-\nabla_l p_F$. Since $G_x+iG_y=iH_F e^{i(n+1)\theta}$ with the axial exponential suppressed, the preceding bounds and Lemma~\ref{rw15:disk} give
\[
 \|(H_F'',kH_F',k^2H_F)\|_*
 \lesssim\|\nabla_l^2 G\|_{2,n}
 \lesssim\|\nabla_l^2F\|_{2,n}.
\]
For the first derivatives, $k^2\le m^2/r^2+L^2$. Also
$|c_3|+|c_\theta|\le 3L$, and $C_F$ is the axial curl.
Thus \eqref{engrec:curl} and the same projection estimate yield, for $b_*=w,rw$,
\begin{align*}
 |g|/\kappa&\le |C_F|+|F_3'|+4L|F|,\\
 \|b_*(g/\kappa,D_kH_F)\|_*
 &\lesssim\|b_*\nabla_lF\|_{2,n}+\|b_*\nabla_lG\|_{2,n}
 \lesssim\|b_*\nabla_lF\|_{2,n}.
\end{align*}
This proves \eqref{engrec:strong}. For \eqref{engrec:strongZ} take the sum of the two estimates with factors $n$ and $L$, respectively. Each Cartesian polarization of $\nabla_lF$ has order $j=n+\varepsilon$ with $|\varepsilon|\le2$. Hence
\[
 \kappa\le n+Lr,\qquad n\le |j|+2,\qquad
 n\|w\nabla_lF\|_{2,n}+L\|rw\nabla_lF\|_{2,n}
 \lesssim\|\nabla_lF\|_{Z,n}.
\]
This also covers the outputs of order zero for $n=1,2$.
\end{proof}

\paragraph{Physical forces with one or two derivatives.}
In III, let $R^2=\Re\lambda$, $K=(n^2+L^2R^2)^{1/2}$ and
$b_c=(\nu/(LR))^{1/3}$. For a physical force with one derivative, we need a bound for $b_c(\|g\|_s+\|\kappa D_kH_F\|_s)$ in the scalar equations, and for a force with two derivatives, we need a bound for
\[
 R^{-s}\sqrt{\nu K/L}\,
 \big(\|\kappa^{-1}D_kg\|_*+\|(H_F'',kH_F',k^2H_F)\|_*\big).
\]
We apply \eqref{engrec:strongZ} to the first quantity and \eqref{engrec:strong} to the second, and use $\Lambda_n=(1+n^2+L^2R^2)^{1/4}\asymp\sqrt K$ for $n\ge1$ in III.

In V, let
$d=1-R^2$, $p=\kappa(1)$, $q=p+d^{-1}$ and
$\delta=(\nu/L)^{1/3}$. Then the two scalar forcing norms are bounded by
$C\delta qD_1$ and $C\delta^{3/2}\sqrt p(D_2+qD_1)$, respectively. In particular, the term with a derivative of the poloidal force satisfies
\[
 \|\kappa^{-1}(\partial_r,k+d^{-1})g\|_*\lesssim D_2+d^{-1}D_1.
\]
Thus, the strong physical forcing in V includes the term $\sqrt pD_2$.
For a sum of the three types of data we apply these derivative bounds
to the corresponding differentiable parts and use the mixed estimate
of Lemma~\ref{rw06:forces} on the rough part.

\subsection{The first angular mode and the velocity Laplacian}
Let $U=r\Delta_{n-1,l}a$ and $B_0=U-W$. Differentiating
\eqref{engrec:velocity}, we obtain
\begin{align}
 \Delta_{n-1,l}(f-2a)&=\Delta_{n+1,l}f+4nf/r^2-2U/r,\nonumber\\
 lr\Delta_{n,l}v_3&=-U'+nU/r-n\Delta_{n+1,l}f
                         +(2n/r)[f'-(n+1)f/r].             \label{engrec:lap}
\end{align}
Indeed, we have $l v_3=-(\partial_r-(n-1)/r)a-nf/r$ and
\begin{align*}
 r\Delta_{n,l}(\partial_r-(n-1)/r)a
  &=r(\partial_r-(n-1)/r)(U/r)=U'-nU/r,\\
 r\Delta_{n,l}(f/r)
  &=f''-f'/r+(1-n^2)f/r^2-L^2 f\\
  &=\Delta_{n+1,l}f-(2/r)[f'-(n+1)f/r].
\end{align*}
\begin{lemma}[Cancellation at angular order one]\label{rw06:axis}
Let $n\ge1$, $W=T\Phi$, $a=\Phi/r$ on the regular branch at the axis,
and $a(1)=0$. For $B_0=r\Delta_{n-1,l}a-W$, we have
\begin{equation}\label{engrec:B}
              \|D_k B_0\|_s\le C_s\|W/r\|_s .
\end{equation}
The constant is independent of $L,n$.
\end{lemma}
\begin{proof}
\emph{Step 1. The bound for $L^2a$ if $n\ge2$.} We first prove that $L^2\|a\|_s\lesssim_s\|W/r\|_s$. Let
$\vartheta=L^2r^2/\kappa^2$. The equation for $a$ is
\[
 -W/r=-a''-(3-2\vartheta)a'/r+
       [L^2+(n^2-1+2\vartheta)/r^2]a,\qquad a(1)=0 .
\]
Let $n\ge2$ and $m_0=r^{1-2s}$. Integrating the two derivative terms by parts, we get
\begin{align*}
 \Re\int_0^1[-a''-(3-2\vartheta)a'/r]\bar a\,m_0\,dr
 &=\|a'\|_s^2-\int_0^1 (1+s-\vartheta)r^{-2s}(|a|^2)'\,dr\\
 &=\|a'\|_s^2+\int_0^1[-r\vartheta'-2s(1+s-\vartheta)]|a/r|^2\,m_0\,dr .
\end{align*}
Here the boundary terms vanish by $a(1)=0$, $a=O(r^{n-1})$ and $s<1$.
By $r\vartheta'=2\vartheta(1-\vartheta)$, we obtain
\[
 \Re(-W/r,a)_s=\|a'\|_s^2+L^2\|a\|_s^2+
 \int_0^1(n^2-1-2s-2s^2+2s\vartheta+2\vartheta^2)|a/r|^2\,m_0\,dr .
\]
Integrating by parts once more, we also have
$s\|a/r\|_s^2=\Re(a',a/r)_s\le\|a'\|_s\|a/r\|_s$.
Therefore, the sum of the first term and the integral is at least
$[s^2+n^2-1-2s-2s^2]\|a/r\|_s^2=[n^2-(1+s)^2]\|a/r\|_s^2\ge0$. By the Cauchy--Schwarz inequality, we get
$L^2\|a\|_s\le\|W/r\|_s$.

\emph{Step 2. The bound for $L^2a$ if $n=1$.} In this case, the horizontal component of order $n-1$ can be constant at
the axis. For example, the constant Cartesian vector $(1,i)$ has
the polar components $v_r=e^{i\theta}$ and $v_\theta=ie^{i\theta}$, so that $f=0$ and $a=-i$ near zero, and the
integral $\int_0^\epsilon |a|^2r^{-1-2s}\,dr$ in Step~1 diverges even for smooth data. We use instead the Green function. In the variable $\ScaledRadius=Lr$, the positive operator is
$-b^{-1}\partial_{\ScaledRadius}(b\partial_{\ScaledRadius})+1+2/(1+\ScaledRadius^2)$, $b=\ScaledRadius^3/(1+\ScaledRadius^2)$.
To obtain the Green function, let $J=I_1$ or $K_1$, $H=J'$ and $Q=1+\ScaledRadius^{-2}$. The modified Bessel equation gives
\[
 H'+H/\ScaledRadius=QJ,\qquad
 H''+\left(\frac1{\ScaledRadius}-\frac{Q'}Q\right)H'
  -\left(Q+\frac1{\ScaledRadius^2}+\frac{Q'}{\ScaledRadius Q}\right)H=0 .
\]
The two coefficients in parentheses are $b'/b$ and $1+2/(1+\ScaledRadius^2)$.
Thus the regular and decaying solutions are $F=I_1'$ and $G=-K_1'$.
With
$\mathcal W(f,g)=fg'-f'g$, by the Bessel equation, we have
\[
 \mathcal W(F,G)=(1+\ScaledRadius^{-2})\mathcal W(I_1,K_1)
 =-(1+\ScaledRadius^2)/\ScaledRadius^3=-1/b(\ScaledRadius).
\]
Here $(\ScaledRadius\mathcal W(I_1,K_1))'=0$ and the constant is $-1$ by
$I_1(\ScaledRadius)\sim\ScaledRadius/2$, $I_1'(\ScaledRadius)\sim 1/2$,
$K_1(\ScaledRadius)\sim\ScaledRadius^{-1}$ and $K_1'(\ScaledRadius)\sim-\ScaledRadius^{-2}$ at zero.
Let $G_L=G-G(L)F/F(L)$, which vanishes at $\ScaledRadius=L$.
Since $(G/F)'=-1/(bF^2)<0$, we have $0\le G_L\le G$ on $(0,L)$.
Set $\widetilde a(\ScaledRadius)=a(\ScaledRadius/L)$ and
$\widetilde f(\ScaledRadius)=(-W/r)(\ScaledRadius/L)$. With $\ScaledRadius_<=\min(\ScaledRadius,y)$ and $\ScaledRadius_>=\max(\ScaledRadius,y)$, the Wronskian gives the derivative jump $-1$ at $\ScaledRadius=y$. Consequently
\[
 L^2\widetilde a(\ScaledRadius)=
 \int_0^L b(y)F(\ScaledRadius_<)G_L(\ScaledRadius_>)\widetilde f(y)\,dy .
\]
We claim that the kernel with respect to
$dy$ satisfies
\[
 0\le b(y)F(\ScaledRadius_<)G_L(\ScaledRadius_>)\le b(y)F(\ScaledRadius_<)G(\ScaledRadius_>)
        \le C\min(y,1)e^{-|\ScaledRadius-y|/2}.
\]
Indeed, by the integral representations of the Bessel functions of order one, we have
\begin{align*}
 I_1'(\ScaledRadius)&=\pi^{-1}\int_0^\pi e^{\ScaledRadius\cos\theta}\cos^2\theta\,d\theta
     \le C e^{\ScaledRadius}\min(1,\ScaledRadius^{-1/2}),\\
 -K_1'(\ScaledRadius)&=\int_0^\infty \sqrt{1+u^2}\,e^{-\ScaledRadius\sqrt{1+u^2}}\,du
 \le C\begin{cases}\ScaledRadius^{-2},&0<\ScaledRadius\le1,\\ e^{-\ScaledRadius}\ScaledRadius^{-1/2},&\ScaledRadius\ge1.\end{cases}
\end{align*}
Here the first bound uses $1-\cos\theta\ge2\theta^2/\pi^2$.
In the second, we substitute $u=\sinh t$ in the integral for $K_1$.
For $\ScaledRadius\le1$, we integrate $(1+u)e^{-\ScaledRadius u}$, and for $\ScaledRadius\ge1$, we use
$\sqrt{1+u^2}\ge1+c\min(u^2,u)$ and split the integral at $u=1$. Therefore, the kernel is bounded by
\[
 \begin{cases}
 Cy^3/\max(\ScaledRadius,y)^2\le Cy, & \ScaledRadius,y\le1,\\
 C\sqrt{y/\ScaledRadius}\,e^{-|\ScaledRadius-y|},\quad y/\ScaledRadius\le 1+|\ScaledRadius-y|, & \ScaledRadius,y\ge1,\\
 C\sqrt{y}\,e^{-y}, & \ScaledRadius\le1\le y,\\
 Cy^3e^{-\ScaledRadius}/\sqrt{\ScaledRadius}, & y\le1\le \ScaledRadius .
 \end{cases}
\]
After conjugation to the Lebesgue measure, the part with $\ScaledRadius,y\le1$ is Hilbert--Schmidt, since
$\int_0^1\ScaledRadius^{1-2s}d\ScaledRadius\int_0^1 y^{1+2s}dy<\infty$.
If $\min(\ScaledRadius,y)\le1\le\max(\ScaledRadius,y)$, the kernel is bounded by the same local integrability and the exponential decay. For $\ScaledRadius,y\ge1$, the conjugating factor grows at most polynomially
in $|\ScaledRadius-y|$, and Schur's test applies. Thus,
$L^2\|a\|_s\lesssim_s\|W/r\|_s$ also for $n=1$.

\emph{Step 3. The first-order equation for $B_0$.} Let $q=n^2/\kappa^2$, so that $rq'=-2q(1-q)$. Subtracting the expressions for $U$ and $W$, we get
\[
 B_0=-2q a'+2(n-q)a/r .
\]
We differentiate this identity and replace $a''$ by
$W/r-(1+2q)a'/r+[L^2+(n^2+1-2q)/r^2]a$.
Let $b_1=(n+2)/r+L^2r/n=(2+n/q)/r$. In $B_0'+b_1B_0$, the coefficients of $a'$ and $a$, multiplied by $r$ and $r^2$, respectively, are
\begin{align*}
 [a']\colon\quad
 &2q(1+2q)-2rq'+2(n-q)-2q(2+n/q)=0,\\
 [a]\colon\quad
 &-2q[L^2r^2+n^2+1-2q]-2rq'-2(n-q)
        +2(n-q)(2+n/q)=2L^2r^2 ,
\end{align*}
where we used
$L^2r^2=n^2(1-q)/q$. Therefore, we have
\[
 B_0'+b_1 B_0=-2n^2W/(r\kappa^2)+2L^2a,\qquad
 b_1=(n+2)/r+L^2r/n .
\]
By the regularity, $a=r^{n-1}(a_0+O(r^2))$, and by the formula for
$B_0$, we get $B_0=O(r^n)$. With $d\mu_s=m_0\,dr=r^{1-2s}dr$, integrating by parts, we obtain
\begin{align*}
 \|B_0'+b_1B_0\|_s^2
 &=\|B_0'\|_s^2+\int_0^1\!
  \left(b_1^2-\frac{(m_0b_1)'}{m_0}\right)|B_0|^2\,d\mu_s
    +[m_0b_1|B_0|^2]_0^1\\
 &\ge \|B_0'\|_s^2+\|k B_0\|_s^2 .
\end{align*}
Indeed, with $A_1=n+2$ and $c_1=L^2/n$, we have
\[
 b_1^2-\frac{(m_0b_1)'}{m_0}-k^2=\frac{A_1^2+2s A_1-n^2}{r^2}
 +\big(2[A_1-1+s]-n\big)c_1+c_1^2r^2\ge0 .
\]
The boundary term at $r=1$ is nonnegative, and
$m_0 b_1 |B_0|^2=O(r^{2n-2s})$ at the axis. By the first-order equation and the
bound for $L^2a$, we obtain \eqref{engrec:B}. In particular, by $n/r\le k$, we have
\[
 \|D_k B_0\|_s\le C_s n^{-1}\|kW\|_s .
\]
This bound also controls the forcing produced by the difference of the viscous operators. With $b=r^{-1}-2L^2r/\kappa^2$, we have
\[
 \nu T B_0 = F_1'+F_2,\qquad
 F_1=\nu B_0',\quad F_2=\nu(bB_0'-k^2B_0).
\]
By $|b|\le k$, we obtain
$\|(F_1,F_2/k)\|_s\le C_s\nu n^{-1}\|kW\|_s$.
For $n=1$, this is a bound for a divergence source without a small angular factor.
\end{proof}

\begin{lemma}[Reconstruction of the modal Laplacian]\label{rw06:lap}
Let $v$ be regular, solenoidal and no-slip. For $n\ge1$, the spin variables
of Lemma~\ref{rw06:sol} satisfy
\begin{equation}\label{engrec:lapgraph}
 \mathcal B_{\ForcingSpace}(\Delta_lv)\lesssim_s
 B(W')+B(\kappa\Delta_{n+1,l} f)
       +\|kW\|_s+\|\kappa k D_k f\|_s .
\end{equation}
For the variables $(W,\omega)$ the corresponding identities and bound are
\begin{align}
 \Phi[\Delta_lv]&=W-2nl\omega,\qquad
 \omega[\Delta_lv]=S\omega+2nlW/\kappa^4, \label{engrec:twist}\\
 \mathcal B_{\ForcingSpace}(\Delta_lv)&\lesssim_s B(W')+\|kW\|_s+
           L\|\kappa^2D_k\omega\|_s+L B(r\kappa S\omega).
 \nonumber
\end{align}
For $n=0$, let $a=\Phi/r$, $b_\theta=v_\theta$ and $W=r\Delta_{1,l}a$. Then
\begin{equation}\label{engrec:ax}
 (\Delta_l v)_r=iW/r,\quad (\Delta_l v)_\theta=\Delta_{1,l}b_\theta,
       \quad lr(\Delta_lv)_3=-W' .
\end{equation}
\end{lemma}
\begin{proof}
\emph{Step 1. The spin variables.} We apply Lemma~\ref{rw06:axis} to $U=W+B_0$ in \eqref{engrec:lap}.
The horizontal weight on $U/r$ is at most $Ck$,
$\kappa n|f|/r^2\le\kappa k^2|f|$, and the axial weight in the
second identity is $Lr$. Only $W'$ and $\Delta_{n+1,l}f$ are estimated in the
mixed norm. Their normalized coefficients, including $n/\kappa$,
are smooth multipliers on the rescaled annulus. This proves
\eqref{engrec:lapgraph}.

\emph{Step 2. The variables $(W,\omega)$.} For a solenoidal field $v_\Delta$, by \eqref{engrec:velocity}, the three polar
components are controlled by $D_k\Phi[v_\Delta]$ and $Lr\kappa\omega[v_\Delta]$ with the
same weights and smooth normalized coefficients. Let $v_\Delta=\Delta_l v$ and
$J=lr v_\theta-nv_3=\kappa^2\omega$. The radial
and azimuthal components of $v_\Delta$ are
\[
 (v_\Delta)_r=(\Delta_{n,l}-r^{-2})v_r-2in v_\theta/r^2,\qquad
 (v_\Delta)_\theta=(\Delta_{n,l}-r^{-2})v_\theta+2in v_r/r^2 .
\]
Multiplying the first identity by $-ir$, we get
\begin{align*}
 \Phi[v_\Delta]
 &=\Phi''-\Phi'/r-k^2\Phi-2nv_\theta/r\\
 &=\Phi''+(-1+2n^2/\kappa^2)\Phi'/r-k^2\Phi-2nl\omega
 =W-2nl\omega .
\end{align*}
For the second amplitude, by the product rule, we have
\begin{align*}
 lr(v_\Delta)_\theta-n(v_\Delta)_3
 &=\Delta_{n,l}J-2l(v_\theta'+v_\theta/r)+2inl v_r/r,\\
 \Delta_{n,l}J&=\kappa^2\Delta_{n,l}\omega+4L^2r\omega'+4L^2\omega,\\
 -2l(v_\theta'+v_\theta/r)+2inl v_r/r
 &=-2L^2r\omega'-4L^2\omega
   +2nl\big[(\Phi'/\kappa^2)'+\Phi'/(r\kappa^2)-\Phi/r^2\big].
\end{align*}
The bracket is $W/\kappa^2$. Adding these identities and dividing by $\kappa^2$, we get
$\omega[v_\Delta]=S\omega+2nl W/\kappa^4$.
For the cross terms, we use $n\le\kappa^2$ and $nL^2r^2/\kappa^4\le1/(4n)$.
The equations for $(W,\omega)$ involve $A$, $bA-ir k^2F_r$ and $\chi_F$.
The first two terms were estimated in Lemma~\ref{rw06:forces}. For the third, by the definition of $\chi_F$, we have
\[
 Lr\kappa|\chi_F|\le (Lr)^2|F_\theta|/\kappa+nLr|F_3|/\kappa.
\]
Since $Lr,n\le\kappa$, the horizontal and axial terms have the weights in $\mathcal B_{\ForcingSpace}(F)$.

\emph{Step 3. The case $n=0$.} Since $v$ is solenoidal, we have $v_r=ia$ and $lv_3=-(a'+a/r)$.
The third identity in \eqref{engrec:ax} follows from
$\Delta_{0,l}(\partial_r+1/r)=(\partial_r+1/r)\Delta_{1,l}$.
Thus
\[
 \mathcal B_{\ForcingSpace}(\Delta_l v)
 \lesssim B((1+Lr)W/r)+B(W')+B((1+Lr)\Delta_{1,l}b_\theta).
\]
Here the horizontal spins have orders $\pm1$ and the axial weight
$Lr$ cancels the denominator $lr$. The physical force in the
swirl equation is $F_\theta$, and the force in the equation for
$W/r$ is $-l\partial_r F_3+il^2 F_r$ with the sign convention of
\eqref{engrec:velocity}. Indeed, for $P(r)=1-r^2$ and $C_\theta(v)=ilv_r-v_3'$, we have
\begin{align*}
 lC_\theta(v)&=-L^2a+(a'+a/r)'=W/r,\\
 C_\theta(ilPv+P' v_r e_3)-ilP C_\theta(v)
 &=-P'(ilv_3+v_r')-P''v_r=(P'/r-P'')v_r=0,\\
 lC_\theta(F)&=il^2 F_r-lF_3'.
\end{align*}
In divergence form, this source has
the weights $Lr(F_r,F_3)$ of the rough axisymmetric estimate.
For differentiable forces,
$F_3'/r$ is the $\theta\theta$ entry of the Hessian of a scalar of order zero,
and $(F_r,F_\theta)/r$ is controlled by the angular derivative of the
horizontal vector. Therefore, for $g_0=-lF_3'+il^2F_r$, we have
\[
\|g_0\|_s\lesssim L\|\nabla_lF\|_{s,0},\qquad
\|g_0'\|_*+\|g_0/r\|_*\lesssim L\|\nabla_l^2F\|_{*,0} .
\]
In particular, the weak forcing norm has the weight $Lr$ on the axial force near the axis.
\end{proof}

\paragraph{Recovery of the momentum equation.}
For $n\ge1$, let $H=il(\lambda-r^2)$, $Q=Hv-2i\Phi e_3$ and $p=p_F+\pi$, where
\[
 \Delta_{n,l}\pi=-4l\Phi,\qquad \pi'(1)=i\nu W(1).
\]
We check the signs of the reduced equations and their converse. The no-slip conditions of Lemma~\ref{rw06:sol} and the flux identity of Lemma~\ref{rw15:wall} give
\[
 E=Q-\nu\Delta_l v+\nabla_l p-F,\qquad
 \operatorname{div}_l E=4l\Phi+\Delta_{n,l}\pi=0,\qquad
 E_r(1)=-i\nu W(1)+\pi'(1)=0.
\]
Since $H'=-2ilr$ and $A[v]=-\Phi'$, we have
\begin{align*}
 A[Q]&=-H\Phi'+H'\Phi,\\
 g[Q]&=(\partial_r+b)(-H\Phi'+H'\Phi)+k^2H\Phi\\
     &=-HW+(H''+bH')\Phi=-HW-4iln^2\Phi/\kappa^2,\\
 \Phi[\Delta_l v]&=W-2nl\omega=U-2nf/r .
\end{align*}
The last equality also follows by subtracting the two horizontal spins in \eqref{engrec:lap}. Using $g[\Delta_l v]=-T\Phi[\Delta_l v]$ and $g[\nabla_l p]=0$, we obtain
\begin{align*}
 -g[E]&=-\nu T(U-2nf/r)+HW+4iln^2\Phi/\kappa^2+g[F],\\
 E_\theta-iE_r&=(-\nu\Delta_{n+1,l}+H)f-H_F-iD_-\pi,\\
 \chi_E&=-\nu(S\omega+2nlW/\kappa^4)+H\omega+2in\Phi/\kappa^2-\chi_F .
\end{align*}
In either formulation the poloidal equation gives $T\Phi[E]=-g[E]=0$. Put $h=\Phi[E]$ and $a_T=r/\kappa^2$. Since $h(1)=0$ and $h=O(r^n)$ at zero,
\[
 0=-\Re\int_0^1(Th)\bar h\,a_T\,dr
   =\int_0^1(|h'|^2+k^2|h|^2)a_T\,dr .
\]
Thus $E_r=0$ and $nE_\theta+lrE_3=0$. In the spin formulation $E_\theta-iE_r=0$ implies $E_\theta=E_3=0$ since $l\ne0$. In the twist formulation $\chi_E=0$ gives the same conclusion by the matrix identity of Lemma~\ref{rw06:sol}.

\subsection{Full Dirichlet Hessian in the mixed norm}
\begin{lemma}[Dirichlet estimate in the regional rough norm]\label{rw06:hessian}
Let $u\in H^1_0(D)^3$ and suppose that its distributional Laplacian
$\Delta_lu$ on the whole disk has finite regional rough norm.
In each of the Regions I--V, we have
\begin{equation}\label{engrec:ell}
 \mathcal B_{\ForcingSpace}(\nabla_l^2u)+\|\nabla_l u\|_{\VelocitySpace_s}
                     \le C\,\mathcal B_{\ForcingSpace}(\Delta_lu).
\end{equation}
Here $u$ need not be solenoidal.
\end{lemma}
\begin{proof}
\emph{Step 1. The estimate with a parameter.} We start with smooth data.
Let $F=\Delta_l u$ for one Cartesian component, and let $b=r^{-s}$
or $b=r^{1-s}$. We first prove that
\[
 \|b\nabla_l^2u\|_2\le C_{s,\ell_0}\|bF\|_2 .
\]
Let $\chi=1$ on $B_{1/4}$ with support in $B_{1/3}$, and let $\psi=1$ on
$B_{1/2}$ with support in $B_{3/4}$, where $B_R=\{r<R\}$. We extend
$\chi F$ by zero and set $U=(\Delta_{\mathbb R^2}-L^2)^{-1}(\chi F)$.
By the weighted multiplier bound on the plane in the proof of Lemma~\ref{rw15:disk}, we have
\[
 \|b D_{\PlanePoint}^2U\|_2+L\|bD_{\PlanePoint}U\|_2+L^2\|bU\|_2\le C_s\|bF\|_2 .
\]
Let $v=u-\psi U$. Then
\[
 R:=\Delta_lv=(1-\chi)F-2D_{\PlanePoint}\psi\cdot D_{\PlanePoint}U-(\Delta\psi)U,
 \qquad v|_{r=1}=0,\qquad R|_{B_{1/4}}=0 .
\]
On the support of $1-\chi$ in the disk, the weight is comparable to one, and
the derivatives of $\psi$ are supported in $1/2\le r\le3/4$. By the
bound for $U$ and $L\ge\ell_0$, we get $\|R\|_2\le C_{s,\ell_0}\|bF\|_2$.
Since $v|_{r=1}=0$, integrating by parts, we have
\[
 \|R\|_2^2=\|\Delta v\|_2^2+2L^2\|D_{\PlanePoint}v\|_2^2+L^4\|v\|_2^2 .
\]
Integrating by parts once more on the unit disk, we get
\begin{align*}
 \|\Delta v\|_2^2-\|D_{\PlanePoint}^2v\|_2^2
 &=\Re\int_{\partial D}(\Delta v-\partial_r^2v)
                                \overline{\partial_r v}\,dS
 =\|\partial_r v\|_{L^2(\partial D)}^2 ,
\end{align*}
since $D_{\PlanePoint}v=(\partial_r v)e_r$ and
$\partial_\theta^2 v(1,\theta)=0$ on the circle. By these two identities, every
entry $g$ of $\nabla_l^2 v$ satisfies $\|g\|_2\lesssim\|R\|_2$. In $B_{1/4}$, we have
$\Delta g=L^2g$, and therefore
\[
 \Delta|g|^2=2|D_{\PlanePoint}g|^2+2L^2|g|^2\ge0,\qquad
 \sup_{B_{1/8}}|g|^2\le C\int_{B_{1/4}}|g|^2 .
\]
Integrating against the weight, we get
\[
 \int_{B_{1/8}} b^2|g|^2
 \le C\|R\|_2^2 \int_0^{1/8} b(r)^2 r\,dr\le C_s\|R\|_2^2.
\]
On $r\ge1/8$, the weight is bounded. Adding the bound for
$\nabla_l^2(\psi U)$, we obtain the estimate with a parameter.

\emph{Step 2. The ordinary norms.} Write $\Omega=\partial_\theta$ on Cartesian entries. Since $[\Omega,\Delta_l]=0$ and $\Omega u_h$ has zero trace, Step~1 and the commutators $[\Omega,\partial_{\PlanePoint_1}]=-\partial_{\PlanePoint_2}$, $[\Omega,\partial_{\PlanePoint_2}]=\partial_{\PlanePoint_1}$ give
\begin{align*}
 \|\nabla_l^2u_h\|_Z
 &\lesssim \|w(1,Lr)\nabla_l^2u_h\|_2+\|w\nabla_l^2\Omega u_h\|_2
 \lesssim \|F_h\|_Z,\\
 L\|rw\nabla_l^2u_3\|_2&\lesssim L\|rwF_3\|_2 .
\end{align*}
Set $g=\nabla_lu$. The identity $r^{-1}\Omega^2g_h=e_\theta\cdot D_{\PlanePoint}(\Omega g_h)$ retains the cancellation of the constant angular mode. Thus
\begin{align*}
 \|w(rL^2,L,r^{-1}\Omega^2)g_h\|_2
 &\lesssim\|\nabla_l^2u_h\|_Z,\\
 L\|w(Lr,\Omega)g_3\|_2
 &\lesssim L\|rw\nabla_l^2u_3\|_2,\\
 L\|wg_3\|_2
 &\lesssim_s L\big(\|rwD_{\PlanePoint}g_3\|_2+\|g_3\|_{L^2(r>1/2)}\big)
 \lesssim_{s,\ell_0} L\|rw\nabla_l^2u_3\|_2 .
\end{align*}
The last line uses \eqref{engfr:hardy} and $L\ge\ell_0$. This proves \eqref{engrec:ell} for the ordinary weighted norms.

\emph{Step 3. The correction in the wall layer.} We fix one Cartesian component of angular order $j$ in II, III or V, and let
$D=\Delta_{j,l}u$. We take $q,\rho$ at order $j$, set $\chi=0$ in II
and write $(1-\chi)D=G+D_b$ with $G=\rho(1-\chi)D$.
On the band $I=[1-h,1]$ in the proof of Lemma~\ref{rw15:mixed}, we have
$h\asymp q^{-1}$ and $\|D_b\|_{L^1(I)}\lesssim h^{1/2}\|G\|_{L^2(I)}$.
Let $\WallCoordinate=(1-r)/h$, and let $\varphi_0,\varphi_1\in C_c^\infty(0,1)$
have integral one and first moments $\tau_j=\int_0^1 \WallCoordinate\varphi_j(\WallCoordinate)\,d\WallCoordinate$ with
$\tau_0\ne\tau_1$. We set
\[
 B(r)=h^{-1}\sum_{j=0}^1 a_j\varphi_j(\WallCoordinate),\qquad
 \begin{pmatrix}1&1\\ \tau_0&\tau_1\end{pmatrix}
 \binom{a_0}{a_1}=
 \binom{\int_I D_b\,dr}{h^{-1}\int_I(1-r)D_b\,dr}.
\]
Then $\sum_j|a_j|\lesssim\|D_b\|_1$ and
$\|B\|_2\lesssim h^{-1/2}\|D_b\|_1$. We define
\[
 u_b(r)=\int_{1-h}^r(r-z)(D_b(z)-B(z))\,dz \quad (r\in I)
\]
and $u_b=0$ for $r<1-h$. Since the zeroth and first moments of $D_b-B$ vanish, both boundary traces vanish, and we have
\begin{align*}
 u_b'(1)&=\int_I(D_b-B)\,dr=0,&
 u_b(1)&=\int_I(1-r)(D_b-B)\,dr=0,\\
 \|B\|_2+h^{-1}\|u_b'\|_2+h^{-2}\|u_b\|_2&\lesssim\|G\|_{L^2(I)} .
\end{align*}
Moreover, we have
\begin{align*}
 \Delta_{j,l}u_b-D_b&=-B+r^{-1}u_b'-(j^2/r^2+L^2)u_b,\\
 \|\Delta_{j,l}u_b-D_b\|_2
 &\lesssim\|B\|_2+h^{-1}\|u_b'\|_2+h^{-2}\|u_b\|_2\lesssim\|G\|_{L^2(I)} ,
\end{align*}
since $r\asymp1$ and $1+|j|+L\lesssim h^{-1}$ on the band.
The remaining Hessian entries, in the orthonormal $(e_r,e_\theta,e_3)$
frame with the angular and axial exponentials suppressed, are
\[
 ij(u_b'/r-u_b/r^2),\quad u_b'/r-j^2u_b/r^2,
 \quad il u_b',\quad -jl u_b/r,\quad -l^2u_b .
\]
Put $P_b=1+|j|+L$ and let $Y_b=P_b$ on horizontal components and
$Y_b=L$ on the axial one. On $I$ the Hessian weights in $\ForcingSpace$
are comparable to $Y_b$ even after the Cartesian shifts by at most two.
The gradient weights in $\VelocitySpace_s$ are bounded by $C P_bY_b$,
and $P_b\lesssim h^{-1}$. Thus the preceding estimates cost at most
$CY_b\|G\|_{L^2(I)}$ for the gradient and all Hessian terms except
$D_b$ in $u_b''=D_b-B$. For this term we have
$|\rho D_b|\le |G|$ and $|\chi D_b|\lesssim|G|$ since
$\rho\gtrsim1$ on $\operatorname{supp}\chi$. As $m\le1$, this also
controls the critical part wherever the two cutoffs overlap.

\emph{Step 4. The correction in the critical layer.} For $D_c=\chi D$, we use the local variables $y,a,K$ of the mixed
projection, now with the order $j$. Let $c=dr/dy$, let
$v=(K^2-\partial_y^2)^{-1}D_c$ on the line, and let
$u_c=-\psi c^2v$ with $\psi$ equal to one on the support of $\chi$
and supported in a slightly larger interior annulus. On this annulus, we have
$c\asymp a$, $|\partial_y^i c|\lesssim_i a$ for $i\ge1$ and
$(1+|j|+LR)/R\lesssim K/a$. Let $d=\psi c^2$. By $\partial_r=c^{-1}\partial_y$,
$\psi D_c=D_c$ and $v_{yy}=K^2v-D_c$, we obtain
\begin{align*}
 \partial_r u_c&=-c^{-1}(d'v+dv_y),\\
 \partial_r^2 u_c-D_c
 &=-\psi K^2v-c^{-2}(2d'-dc'/c)v_y
      -c^{-2}(d''-d'c'/c)v .
\end{align*}
Here the primes on $c$ and $d$ are $y$-derivatives, and the coefficients of $v_y$ and $v$ in the last line
are bounded, since $|c'|+|c''|\lesssim a$ and $c\asymp a$.
By $K\gtrsim1$ and
$K^2\|v\|+K\|v_y\|\lesssim\|m\widehat{D_c}\|_2$, we have
\[
 (K/a)^2\|u_c\|+(K/a)\|\partial_ru_c\|+
 \|\Delta_{j,l}u_c-D_c\|\lesssim\|m\widehat{D_c}\|_2
\]
in $L^2(dy)$. Put $P=1+|j|+LR$, $Q=K/a$, and let
$Y=R^{-s}P$ on horizontal components and $Y=R^{-s}LR$ on the axial one.
For the Hessian entries the $\ForcingSpace$ weights are comparable to
$Y$. For the gradient entries of order $j'$ with $|j'-j|\le1$, the
$\VelocitySpace_s$ weights are bounded respectively by
\[
 w(rL^2+L+(j')^2/r)\lesssim R^{-s}P^2/R,\qquad
 wL(1+|j'|+Lr)\lesssim R^{-s}LP .
\]
Both bounds are at most $CYQ$, also when $LR$ is small. The formulas
in Step~3 bound the nonradial Hessian entries by
$C(Q|u_c'|+Q^2|u_c|)$, and the same bound holds for $Q|\nabla_lu_c|$.
Together with $u_c''-D_c$, these terms are therefore controlled, after
weighting and changing measure, by
$(Ra)^{1/2}Y\|m\widehat{D_c}\|_2$. This is bounded by the critical
input norm by the localized reciprocal estimates in
Section~\ref{engfr:section}. For $D_c$ itself the critical output
contains $\chi D_c$, controlled by the cutoff multiplier estimate.
Its exterior part is controlled by $(1-\chi)\rho D$ since $D_c=\chi D$.

\emph{Step 5. Conclusion.} The function
$u-u_b-u_c$ has zero wall trace, and the ordinary $\ForcingSpace$ norm of its Laplacian is bounded
by the rough norm of $\Delta_lu$. Applying Step~2 to it
and summing the squared modal estimates, we obtain
\eqref{engrec:ell}, including the shifted Cartesian radial components.
In II, where only the wall multiplier is present, we take $u_c=0$.
The shifts by at most two have bounded multiplicity and the shifted
symbols are comparable by Section~\ref{engfr:section}.
For fixed parameters the mixed and ordinary forcing norms are equivalent
since $K\ge1$, the cap is finite and $\inf_{j,r}\rho_j(r)>0$.
Approximate $\Delta_lu$ in the ordinary forcing norm by smooth data as
in Lemma~\ref{rw15:weak}. The Dirichlet solutions converge in $H^1_0$
by $\ForcingSpace\subset H^{-1}(D)^3$ and coercivity. Their derivatives
therefore have the asserted distributional limits in \eqref{engrec:ell}.
Only this identification uses equivalence for fixed parameters.
\end{proof}

\begin{lemma}[Velocity and pressure traces at the no-slip wall]\label{rw06:traces}
Let $v$ be regular, solenoidal and no-slip. At $r=1$, we have
\begin{align*}
 v_r'&=0,\qquad v_\theta'=f'\quad(n\ge1),\\
 W&=\Delta_l\Phi=i(\partial_\theta\partial_r v_\theta+il\partial_r v_3).
\end{align*}
In I--IV, the sum of the $H_l^{1/2}$ norms of $\partial_rv_h$ and
$\Delta_l\Phi$ is bounded by
$C(\|\nabla_l v\|_{\VelocitySpace_s}+\mathcal B_{\ForcingSpace}(\nabla_l^2 v))$.
In V, the modal bounds for these traces follow from
$\sqrt q\,|W(1)|+\sqrt q\,p|f'(1)|$ for $n\ge1$, and from the
axisymmetric radial and swirl traces for $n=0$.
\end{lemma}
\begin{proof}
At the wall, the divergence equation gives $v_r'(1)=0$, and its radial derivative gives
$v_r''=-\partial_\theta\partial_rv_\theta-il\partial_rv_3$.
Since $\Phi=-irv_r$ and $\Phi(1)=\Phi'(1)=0$, we have $W(1)=\Phi''(1)=-iv_r''(1)$.

For I--IV, let $P=1+|n|+L$, and choose an outer band $I$ of length
comparable to $P^{-1}$, disjoint from $\operatorname{supp}\chi$ in III.
Integrating from $r\in I$ to the wall, averaging over $I$ and using $\int_I\rho^{-2}dr\lesssim |I|$, we get
\[
 (1+|n|+L)^{1/2}|g(1)|
 \lesssim (1+|n|+L)\|g\|_{L^2(I)}+\|\rho g'\|_{L^2(I)}.
\]
We apply this to $\partial_rv_h$ and to
$\partial_\theta\partial_r v_\theta+il\partial_rv_3$.
The first term on the right-hand side is bounded by the $\VelocitySpace_s$ norm of the gradient on the band, since
$P|n|\lesssim P^2$ on the horizontal components and the factor on the
axial component is $PL$. For the second term, the Hessian norm in $\ForcingSpace$ has the weight
$1+|n|+L$ on the horizontal components and $L$ on the axial component. In V, we have $q\gtrsim P$ and
$p\gtrsim_{\ell_0}1$. Summing the squared modal estimates, we obtain
the $H_l^{1/2}$ bounds.
\end{proof}

\subsection{The exterior observation in Region III}
\begin{lemma}[Exterior weighted gradient in Region III]\label{rw06:exterior}
Let $n\ge1$, $h=\sqrt{\nu/L}\le R^2$, $R\le\sqrt{1-c_0}$,
$\mathrm{Re}\,\lambda=R^2$, $K=(n^2+L^2R^2)^{1/2}$,
$b_c=(h^2/R)^{1/3}$ and $A_0=R^{-s}\sqrt{\nu L}$. Let
\[
 r_1=(3R-R^2)/2,\qquad \eta=(Lr+R/r)^{-\sigma},\qquad \xi=1+\eta ,
\]
where $0<\sigma<\min(1/4,1-s)$.
Suppose that the no-slip radial solution is decomposed as
$\Phi=\Phi_1+\Phi_2$, with $\Phi_2$ and $\chi$ supported in the critical
annulus inside $(R/2,r_1)$, and that the regional inverse gives
\[
 A_0\sqrt K\|D_k\Phi_1\|_*+
 \nu\|(\rho(1-\chi)\partial_rW,kW)\|_s+
 \nu\|\kappa kD_k f\|_s\lesssim\mathcal R .
\]
Suppose also that the poloidal equation is
\[
 -\nu T(U-2nf/r)+il(\lambda-r^2)W+4iln^2\Phi/\kappa^2
 =F_1'+F_2+F_3+F_4
\]
and that
the data in $\mathcal R$ include the ordinary exterior terms
$\|\rho(1-\chi)(F_1,F_2/k)\|_s+b_c\|F_4\|_s$. Then
\begin{equation}\label{engrec:xi}
 A_0\|\xi D_k\Phi_1\|_*\lesssim
 \mathcal R+(A_0/L)\|\mathbf1_{\{r>r_1\}}\eta F_3/r\|_* .
\end{equation}
Here $F_3$ denotes a scalar poloidal source, distinct from the axial
component of the physical force $F$. For the weak and first strong physical forces, we have $F_3=0$. For the second
strong force $F_3=-g$, the last term is bounded by a constant times
$(A_0/L)\|\xi\nabla_l^2F\|_{2,n}$ by the proof of \eqref{engrec:curl}, which is pointwise in $r$. The characteristic function in \eqref{engrec:xi} multiplies the differentiated force.
\end{lemma}
\begin{proof}
\emph{Step 1. The weighted energy inequality.} Let $\zeta$ be a cutoff with $\zeta=0$ on $r\le r_1$, $\zeta=1$ on $r\ge r_1+cR$
and $|\zeta^{(j)}|\lesssim R^{-j}$, where $c=c(c_0)$ is small. On its support, we have
$r^2-R^2\gtrsim r^2$ and $\Phi=\Phi_1$. On $r<r_1+cR$, we have
$\eta\lesssim1$. Let $z=\zeta\Phi$, $m=\zeta/[il(\lambda-r^2)]$,
$c_\lambda=4n^2/[\kappa^2(\lambda-r^2)]$ on $r>r_1$ and $c_\lambda=0$ on $r\le r_1$.
By the regional equation, we have
\[
 (T+c_\lambda)z=[T,\zeta]\Phi+
 m\{F_1'+F_2+F_3+F_4+\nu TU-2\nu nT(f/r)\}.
\]
Let $u=\eta z$, $q_\eta=(\log\eta)'$ and $a_T=2L^2r/\kappa^2$, so that $[T,\zeta]\Phi=2\zeta'\Phi'+\zeta''\Phi+(r^{-1}-a_T)\zeta'\Phi$.
Integrating by parts in $r\,dr$, we get
\[
 -\mathrm{Re}(Tz,\eta^2z)_*
 =\|u'\|_*^2+
 \int_0^1(k^2-2n^2L^2/\kappa^4-q_\eta^2-a_Tq_\eta)|u|^2r\,dr .
\]
The absolute values of the last three terms in the bracket are at most $k^2$ times
$8/27$, $\sigma^2$ and $\sigma/2$, respectively. Indeed, $|rq_\eta|\le\sigma$,
and the first and last ratios are bounded by $2x/(1+x)^3$ and
$2\sigma x/(1+x)^2$ with $x=(Lr/n)^2$. Since $\Re c_\lambda\le0$ on the support of $z$, we obtain
\[
 c_\sigma=1-8/27-\sigma^2-\sigma/2>0,\qquad
 -\mathrm{Re}((T+c_\lambda)z,\eta^2z)_*
 \ge\|u'\|_*^2+c_\sigma\|ku\|_*^2 .
\]
By $z(1)=0$ and $|q_\eta|+1/r\lesssim k$, for any right-hand side $G_1'+G_2$, we get
\[
 \|\eta D_k z\|_*\lesssim\|\eta G_1\|_*+\|\eta G_2/k\|_* .
\]
Since $|\zeta'|\lesssim k$,
$|\zeta''|\lesssim k^2$ and $\eta\lesssim1$ on the transition, the contribution of $[T,\zeta]\Phi$ to this bound is at most $C\|D_k\Phi_1\|_*$.

\emph{Step 2. The terms on the right-hand side.} For the weak and viscous terms, we claim that
\[
 \sup_{r>r_1}(A_0/L)\eta r^{s-2}/\rho\lesssim1 .
\]
Indeed, away from the wall, we have $\rho\asymp1$ and
$R^{-s}h\eta r^{s-2}\le R^{-s-\sigma}h r^{s+\sigma-2}
\lesssim h/R^2\le1$. In a fixed neighborhood of the wall, we have $\eta\lesssim_{\ell_0}1$,
$\rho\ge\min(1,h^{1/2}p^{3/4})$ with $p=(n^2+L^2)^{1/2}$, and
$h^{1/2}\le R$, which gives the same bound.
We also have $|m|+|m'|/k\lesssim1/(Lr^2)$ and
\[
 mF_1'=(mF_1)'-m'F_1,\qquad
 mTv=(mv')'+[m(r^{-1}-a_T)-m']v'-mk^2v .
\]
By the claim, the terms $mF_1$, $m'F_1/k$ and $mF_2/k$ are bounded in the weighted estimate. For the viscous terms, we use
$U=W+B_0$ with $\|D_kB_0\|_s\lesssim\|W/r\|_s$ and
$n|D_k(f/r)|\lesssim\kappa k|D_k f|$.
The coefficient of $F_4$ satisfies
\[
 (A_0/L)\eta r^{s-2}/k\le R^{-s-\sigma}h r^{s+\sigma-1}
 \lesssim h/R\le b_c .
\]
For $F_3$, we use $1/(r^2k)=1/(r\kappa)\le1/r$. Adding the region on
which $\eta$ is bounded, we obtain \eqref{engrec:xi}, uniformly as $LR\to0$.
For $n=0$, where the bound $k\ge1/r$ is not available, the
estimate for $\xi(\partial_r,L)\Phi_1$ follows directly from the separate axisymmetric radial inverse.
\end{proof}

\paragraph{Use of the radial estimates.}
We insert the physical force by Lemma~\ref{rw06:forces} and match the three
wall values by Lemma~\ref{rw06:sol}. In II and IV, we apply
\eqref{engrec:twist} to the coupled estimates for $W$ and $\omega$. In III and V, we
apply \eqref{engrec:lapgraph} to $W$ and $f$, and in III, we also use
Lemma~\ref{rw06:exterior}. In both cases, by Lemmas~\ref{rw06:hessian}
and~\ref{rw06:traces}, the resulting bound for $\Delta_l v$ gives the bounds for
the Cartesian Hessian, the weighted gradient and the two physical wall
traces. For the zero angular mode, we use \eqref{engrec:ax}, and for I, we use the ordinary
Dirichlet estimate. In each case, the spin equation is that of the
coupled inverse with its prescribed body force and wall correction.

\subsection{Cartesian reconstruction at the axis}
\label{engtrrec:section}
Let $L=|l|\ge\ell_0$, $N=|n|\ge1$, $\kappa^2=N^2+L^2r^2$,
$k=\kappa/r$ and $D_k=(\partial_r,k)$, and let $\|\cdot\|_s$ be the norm with the
radial weight $r^{1-2s}dr$, $1/2\le s<1$. In $\|\nabla_lV\|_{\VelocitySpace_s}$, the Cartesian derivative is taken first, and then the
angular derivative of the Cartesian components. Without the angular factor, we write
\[
 V=V^p+V^o,\quad
 V^p=(i\Phi/r,-n\Phi'/\kappa^2,-lr\Phi'/\kappa^2),\quad
 V^o=(0,lr\Omega,-n\Omega),\quad W=T\Phi .
\]
Both parts are solenoidal, and they vanish at the wall by
$\Phi(1)=\Phi'(1)=\Omega(1)=0$. Here $\Omega$ is the twist amplitude.

\begin{lemma}[Angular cancellation in the plane div--curl estimate]\label{rw06:timeproj}
Let $B_l$ be a multiplier on the plane with the symbol
$\zeta_i\zeta_j/(|\xi|^2+L^2)$, where $\zeta=(\xi_1,\xi_2,l)$.
Let $P_*$ remove the angular mean of a scalar Cartesian output at each
radius. With $\|h\|_u=\|r^{-u}h\|_{L^2(\mathbb R^2)}$, we have
\begin{equation}\label{engtrrec:weighted}
 \|B_l h\|_u\lesssim_u\|h\|_u\quad(-1<u<1),\qquad
 \|P_* B_l h\|_{s+1}\lesssim_s\|h\|_{s+1}.
\end{equation}
\end{lemma}
\begin{proof}
The unweighted $L^2$ bound for the multiplier is uniform in $l$. Away from the origin, the kernels
satisfy
\[
|K_l(\PhysicalPoint)|\lesssim |\PhysicalPoint|^{-2},\qquad |\nabla K_l(\PhysicalPoint)|\lesssim|\PhysicalPoint|^{-3} .
\]
These bounds follow by differentiating the heat-kernel integral for
$(L^2-\Delta_{\PlanePoint})^{-1}$ and using
$L^a e^{-L^2t}\lesssim_a t^{-a/2}e^{-L^2t/2}$.
We split into annuli $|\PhysicalPoint|\sim a$, $|\PhysicalPoint'|\sim b$ with
dyadic radii. For comparable annuli, we use the unweighted bound.
By the kernel bound, the weighted operator norm on one pair is at most
$C(b/a)^{1+u}$ for $b\ll a$ and
$C(a/b)^{1-u}$ for $a\ll b$. After $P_*$, we can replace the kernel for $a\ll b$ by
$K_l(\PhysicalPoint-\PhysicalPoint')-K_l(-\PhysicalPoint')$ followed by the angular projection. By the gradient bound, this
gives an additional factor $a/b$, so that the exponent becomes $2-u>0$ at $u=s+1$.
Summing the two geometric series, we obtain \eqref{engtrrec:weighted}. The identity
component of a multiplier has no off-diagonal blocks.
\end{proof}

\begin{lemma}[Cartesian derivative bounds for nonzero angular modes]\label{rw06:timegraph}
For a solenoidal no-slip mode with $N=|n|\ge1$, the
poloidal and twist amplitudes satisfy
\begin{align}
 \|V\|_{\VelocitySpace_s}+\|\nabla_l V\|_{\ForcingSpace_s}
 &\lesssim\|W\|_s+L\|r\kappa D_k\Omega\|_s,\label{engtrrec:low}\\
 \|\nabla_l V\|_{\VelocitySpace_s}
 &\lesssim\|kW\|_s+L\|\kappa^2D_k\Omega\|_s,\label{engtrrec:tan}\\
 \|\nabla_l^2V\|_{\ForcingSpace_s}
 &\lesssim\|D_kW\|_s+L\|r\kappa S\Omega\|_s
                      +L\|\kappa^2D_k\Omega\|_s.\label{engtrrec:hess}
\end{align}
\end{lemma}
\begin{proof}
\emph{Step 1. The poloidal part.} Since $V^p$ vanishes at the wall, the distributional divergence and curl of its zero extension have no
boundary terms. Let $d=\Phi'/\kappa^2$. Then
\begin{align*}
 (\operatorname{curl}_l V^p)_r&=(in/r)(-lr d)-il(-nd)=0,\\
 (\operatorname{curl}_l V^p)_\theta
 &=il(i\Phi/r)+l(rd)'=lr\big[d'+d/r-\Phi/r^2\big],\\
 (\operatorname{curl}_l V^p)_3
 &=-n(rd)'/r+n\Phi/r^2=-n\big[d'+d/r-\Phi/r^2\big].
\end{align*}
The bracket equals $W/\kappa^2$, so that the curl has the magnitude $|W|/\kappa$.
By the div--curl identity on the plane, each component of
$\nabla_l V^p$ is a sum of multipliers of Lemma~\ref{rw06:timeproj} applied to this curl.
The Cartesian components of $\nabla_l V_h^p$ have angular frequencies
$|m|\le N+2$, and the component with $m=0$ is annihilated by
$\partial_\theta^2$. By the second bound of \eqref{engtrrec:weighted}, the singular horizontal term in
\eqref{engtrrec:tan} satisfies
\[
 \|r^{-1}\partial_\theta^2\nabla_l V_h^p\|_s
 \lesssim N^2\|W/(r\kappa)\|_s\lesssim\|kW\|_s.
\]
For the other horizontal terms, we apply the first bound of \eqref{engtrrec:weighted} with $u=s$ and $u=s-1$, multiplied by $L$ and $L^2$, respectively.
For the axial terms, the multipliers are $C L(1+N)$ and $L^2r$.
Including the factor $1/\kappa$ in the curl, these multipliers are bounded by $Ck$, since
$L(1+N)r+L^2r^2\lesssim\kappa^2$. This proves
\eqref{engtrrec:tan} for $V^p$, including $N=1,2$.
For the gradient in $\ForcingSpace_s$ the first bound alone gives
\[
 \|\nabla_lV^p\|_{\ForcingSpace_s}
 \lesssim N\|W/\kappa\|_s+L\|W/\kappa\|_{s-1}\lesssim\|W\|_s .
\]
For a single nonzero polar angular mode, $\|V\|_{\VelocitySpace_s}\lesssim\|\nabla_l V\|_{\ForcingSpace_s}$. Indeed, in Cartesian components
\begin{align*}
 r^{-1}\partial_\theta^2 V_h
 &=-e_r\cdot D_{\PlanePoint} V_h+
        e_\theta\cdot\partial_\theta D_{\PlanePoint} V_h,\\
 L(1+N+Lr)|V_3|
 &\le 2Lr\big(r^{-1}|\partial_\theta V_3|+L|V_3|\big).
\end{align*}
The second line uses $N\ge1$. The two remaining horizontal terms contain the axial derivative $ilV_h$.

\emph{Step 2. The twist part.} For $V^o$, the Cartesian horizontal and axial gradients are bounded
pointwise by $CLr|D_k\Omega|$ and $CN|D_k\Omega|$, and
their $\VelocitySpace_s$ multipliers are at most $C\kappa^2/r$ and
$CL\kappa$, respectively. This proves the first two bounds for $V^o$.

\emph{Step 3. The scalar Dirichlet estimate.} For the second derivatives, we first consider a scalar component $v$ with zero Dirichlet data. Let $f=\Delta_l v$, let $\eta$ be a cutoff supported in $r<1/2$ with $\eta=1$ for $r<1/4$, and let $w$ solve $(\Delta_{\PlanePoint}-L^2)w=\eta f$ on the plane. The interior source satisfies
\[
 \|\eta f\|_{L^1(D)}
 \le\|r^{-u}f\|_2\,\|\eta r^u\|_2
 \lesssim_u\|f\|_u,\qquad u>-1 .
\]
Let $\chi$ be a cutoff supported in $r<3/4$ with $\chi=1$ near $\operatorname{supp}\eta$. We estimate the Hessian of $\chi w$ by \eqref{engtrrec:weighted}. On $\operatorname{supp}\nabla\chi$, the Bessel kernels are evaluated at a fixed distance from the source, so that the terms with derivatives of $\chi$ are bounded by $C_{\ell_0}\|\eta f\|_1$.

The remainder $v-\chi w$ has zero Dirichlet data. Its source vanishes near the origin and is bounded in the ordinary $L^2$ norm. For a function $h$ with zero Dirichlet data, integrating by parts, we get
\[
 \|(\Delta_{\PlanePoint}-L^2)h\|_2^2
 =\|\Delta_{\PlanePoint}h\|_2^2+2L^2\|\nabla_{\PlanePoint}h\|_2^2+L^4\|h\|_2^2 .
\]
By the Dirichlet estimate on the disk, the unweighted Hessian of $v-\chi w$ is bounded uniformly in $L$. Near the origin, where the source vanishes, each component $g$ of this Hessian satisfies
\[
 (\Delta_{\PlanePoint}-L^2)g=0,\qquad
 \Delta_{\PlanePoint}|g|^2=2|\nabla_{\PlanePoint}g|^2+2L^2|g|^2\ge0 .
\]
By the mean-value inequality, $g$ is bounded on a smaller disk by its unweighted $L^2$ norm. Since $\int_0^{1/4}r^{1-2u}\,dr<\infty$ for $u<1$, this gives the weighted norm near the origin. Away from the origin, the weight is bounded. Combining the two parts, we obtain
$\|\nabla_l^2v\|_u\lesssim_{u,\ell_0}\|\Delta_l v\|_u$ for $|u|<1$.

\emph{Step 4. The Laplacian.} Applying Step~3 with $u=s$ and $u=s-1$ and using the finite angular
frequency shifts, we reduce \eqref{engtrrec:hess} to a bound for the weighted Laplacian.
By $\Delta_l V^p=-\operatorname{curl}_l\operatorname{curl}_l V^p$, we have
\[
 \Delta_l V^p=(iW/r,-n(W/\kappa^2)',-l[2W/\kappa^2+r(W/\kappa^2)']).
\]
The horizontal weight is bounded by $C\kappa$, and the axial weight is $Lr$. Since $Lr,N\le\kappa$ and $|\kappa'/\kappa|\le1/r$, the weighted Laplacian of $V^p$ is bounded by $C\|D_k W\|_s$. For the horizontal spins of $V^o$, we have
\[
 \Delta_{n\pm1,l}(r\Omega)=rS\Omega+
 2(1-L^2r^2/\kappa^2)\Omega'\mp2n\Omega/r ,
\]
and the axial Laplacian is $-n(S\Omega-2L^2r\Omega'/\kappa^2)$.
These identities give the other terms in \eqref{engtrrec:hess}.
\end{proof}

\begin{lemma}[Cartesian derivative bounds for the axisymmetric mode]\label{rw06:timeaxis}
For $n=0$, let $a=\Phi/r$, $b=V_\theta$, $c=b/r$ and
$h=a'+a/r$. Then $V=(ia,b,-h/l)$ and $\Delta_{1,l}a=W/r$.
For regular solutions with the no-slip wall condition, we have
\begin{align*}
 \|\nabla_l V\|_{\VelocitySpace_s}
 &\lesssim \|(r^{-1},L)W\|_s+
            \|(1+Lr)^2(c',Lc)\|_s,\\
 \|V\|_{\VelocitySpace_s}&\lesssim\|W\|_s+\|(1+Lr)^2c\|_s,\\
 \|\nabla_l^2V\|_{\ForcingSpace_s}
 &\lesssim\|(\partial_r,r^{-1},L)W\|_s+
             \|(1+Lr)\Delta_{1,l}b\|_s .
\end{align*}
\end{lemma}
\begin{proof}
\emph{Step 1. The bounds for $a$.} For $u=s$ and $u=s-1$, let $A=r^{-u}a$, and use the unweighted radial measure $r\,dr$.
We have $A(0)=A(1)=0$, since $a=O(r)$ and $|u|<1$.
Expanding the conjugated operator, we get
\begin{align*}
 -r^{-u}\Delta_{1,l}(r^u A)
 &=-A''-(1+2u)A'/r+[(1-u^2)/r^2+L^2]A,\\
 \Re(-W/r,a)_u
 &=\|A'\|_*^2+(1-u^2)\|A/r\|_*^2+L^2\|A\|_*^2 ,
\end{align*}
since the additional term with the first derivative gives
$-u[|A|^2]_0^1=0$. By $r^{-u}a'=A'+uA/r$, we obtain
\begin{align*}
 \|(a',a/r,La)\|_u^2&\lesssim_s\|W/r\|_u\|a\|_u,\\
 L\|(a',a/r,La)\|_u&\lesssim_s\|W/r\|_u .
\end{align*}
For $u=s$, we can also use
$|(-W/r,a)_s|\le\|W\|_s\|a/r\|_s$. Thus for $D_a=(a',a/r,La)$,
\[
 \|D_a\|_s+L\|D_a\|_{s-1}\lesssim_s\|W\|_s,\qquad
 L\|D_a\|_s\lesssim_s\|W/r\|_s .
\]

\emph{Step 2. The bound for $a'-a/r$.} Let
$g=a'-a/r$ and $H=W/r+L^2a$. The regular solution satisfies
\[
 h'=H,\qquad (r^2g)'=r^2 H,\qquad
 g(r)/r=\int_0^1t^2H(tr)\,dt .
\]
Changing variables in $r^{1-2s}dr$, we have
$\|H(t\,\cdot)\|_s\le t^{s-1}\|H\|_s$, and therefore
\[
 \|g/r\|_s\le\int_0^1t^{s+1}\,dt\,\|H\|_s
 \lesssim_s\|W/r\|_s .
\]

\emph{Step 3. The first derivatives.} The horizontal Jacobian is
\[
 D_{\PlanePoint}(ae_r)=\tfrac12(a'+a/r)I+
  \tfrac12g
  \begin{pmatrix}\cos 2\theta&\sin 2\theta\\\sin 2\theta&-\cos 2\theta\end{pmatrix}.
\]
The angular derivatives annihilate the term proportional to $I$. For the axial derivative of $ae_r$ the angular order is one. In particular,
\[
 \|r^{-1}\partial_\theta^2\nabla_l(ae_r)\|_s
 \lesssim\|g/r\|_s+L\|a/r\|_s\lesssim_s\|W/r\|_s .
\]
The axial component is $-h/l$. Since $h'=W/r+L^2a$, Step~1 gives
\begin{align*}
 \|(1,Lr)h\|_s &\lesssim\|D_a\|_s+L\|D_a\|_{s-1}\lesssim_s\|W\|_s,\\
 \|(1,Lr)(h',Lh)\|_s
 &\lesssim\|(r^{-1},L)W\|_s+L\|D_a\|_s+L^2\|D_a\|_{s-1}\\
 &\lesssim_s\|(r^{-1},L)W\|_s .
\end{align*}
These are the axial weights since $D_{\PlanePoint}h=h'e_r$ has order one. The remaining horizontal gradient terms are bounded by $L\|D_a\|_s+L^2\|D_a\|_{s-1}$.
For the swirl, let $J_0$ be the quarter turn, which maps $e_r$ to $e_\theta$. Since $b=rc$, by the same formula, we have
\[
 D_{\PlanePoint}(be_\theta)=J_0 D_{\PlanePoint}(be_r),\qquad
 b'+b/r=2c+rc',\qquad b'-b/r=rc' .
\]
Thus $rc'$ multiplies the matrix which depends on $\theta$, while $2c+rc'$ multiplies the constant matrix. This gives
\[
 r^{-1}|\partial_\theta^2\nabla_l(be_\theta)|
 \lesssim |c'|+L|c|,\qquad
 L(1+Lr)|\nabla_l(be_\theta)|
 \lesssim (1+Lr)^2(|c'|+L|c|).
\]

\emph{Step 4. The second derivatives.} The polar components of the Laplacian are
\[
 (\Delta_l V)_r=iW/r,\qquad
 (\Delta_l V)_\theta=\Delta_{1,l}b,\qquad
 (\Delta_l V)_3=-W'/(lr).
\]
Here the last identity follows from
$(r(\Delta_lV)_r)'+ilr(\Delta_lV)_3=0$. Applying the scalar
Dirichlet estimate to the Cartesian components, we obtain the last bound.
\end{proof}

\paragraph{Summation of the ordinary estimates.}
We apply Lemma~\ref{rw06:timegraph} for $|n|\ge1$ and
Lemma~\ref{rw06:timeaxis} for $n=0$, and we sum the squared bounds by the orthogonality in $\theta$. The horizontal Cartesian components have the
two shifts in Lemma~\ref{rw06:sol}, and the angular projection in
Lemma~\ref{rw06:timeproj} removes exactly the constant Cartesian
output in the singular term $r^{-1}\partial_\theta^2$.

\section[The interior scalar equation]{The scalar estimate at an interior critical circle}
\label{engin:section}
Fix $0<c_0<1$. Let $L=|l|>0$, $n\ge1$, $R=\sqrt{\Re\lambda}>0$ with $R^2\le1-c_0$, and $\tau=\operatorname{sgn}l$.
The spectral point is $\lambda=R^2(1+ib)$, where $b=\Im\lambda/R^2$. We assume that
\begin{equation}
 t=\frac{\nu}{LR^4}\le1,\qquad J=LR,\qquad tJ^3\le1,
 \qquad |b|=|\Im\lambda|/R^2\le\epsilon\sqrt t . \label{engin:range}
\end{equation}
Since $tJ^3=\nu L^2/R$, the condition $tJ^3\le1$ is equivalent to $R\ge\nu L^2$. Let
$\ScaledRadius=r/R$, $B=1/R$, $\kappa^2=n^2+J^2\ScaledRadius^2$, $k=\kappa/\ScaledRadius$, $K=\kappa(1)$,
$D_{k,\ScaledRadius}=(\partial_{\ScaledRadius},k)$, $\alpha=n^2/\kappa^2$ and $d=t^{1/3}$.
Unless otherwise specified, $1/2\le s<1$. The critical circle is $\ScaledRadius=1$,
and the pipe wall is $\ScaledRadius=B\ge(1-c_0)^{-1/2}>1$. We define
\begin{align*}
 T&=\partial_{\ScaledRadius}^2+(2\alpha-1)\ScaledRadius^{-1}\partial_{\ScaledRadius}-k^2,
 &\mathcal H\phi&=\ScaledRadius\Delta_{n-1,J}(\phi/\ScaledRadius),\\
 w&=T\phi, &u&=\mathcal H\phi,\\
 P_0\phi&=-tTu+i\tau(1-\ScaledRadius^2+ib)w,
 &P\phi&=P_0\phi+4i\tau\alpha\phi .
\end{align*}
Here $\Delta_{m,J}=\partial_{\ScaledRadius}^2+\ScaledRadius^{-1}\partial_{\ScaledRadius}-m^2/\ScaledRadius^2-J^2$.
We impose regularity at zero and the auxiliary boundary conditions $\phi(B)=w(B)=0$.
The measures for $\|\cdot\|_*$ and $\|\cdot\|_s$ are $\ScaledRadius\,d\ScaledRadius$ and $\ScaledRadius^{1-2s}d\ScaledRadius$.
Let $e(\phi)=\|D_{k,\ScaledRadius}\phi\|_*$, $G_0(f)=\|D_{k,\ScaledRadius} f\|_*$ and $G_1(f)=\|\kappa^{-1}D_{k,\ScaledRadius} f\|_*$.
The strong source in the original variables is $F(r)=Lf(r/R)$. The function
$w=T\phi$ satisfies $w(B)=0$, while the viscous term in the equation is $Tu$.
Both derivatives are controlled in a weighted measure $a_s \ScaledRadius\,d\ScaledRadius$,
where $a_s$ is equivalent to $\ScaledRadius^{-2s}$. More precisely, we have
\begin{equation}
 a_s\asymp_s \ScaledRadius^{-2s},\quad |(\log a_s)'|\le C_s/\ScaledRadius,\quad a_0=1,\qquad
 -\Re\int_0^B Tu\,\overline w\,a_s \ScaledRadius\,d\ScaledRadius
 \ge c_s\bigl(\|D_{k,\ScaledRadius} u\|_s^2+\|D_{k,\ScaledRadius} w\|_s^2\bigr) .\label{engin:visc}
\end{equation}
\subsection{Coercivity of the auxiliary viscous operator}
\label{engin:visc-proof}
\begin{proposition}[Weighted viscous coercivity]\label{rw07:coercive}
For every $0\le s<1$, $n\ge1$, $J\ge0$, $B>0$, and every regular angular mode
$\phi=\ScaledRadius^n a(\ScaledRadius^2)$ with $\phi(B)=T\phi(B)=0$, we have
\begin{equation}
 -\Re\int_0^B T\mathcal H\phi\,\overline{T\phi}\,\ScaledRadius^{1-2s}d\ScaledRadius
 \ge 10^{-4}(1-3/\sqrt{10})(1-s)^2
 \left(\|D_{k,\ScaledRadius} T\phi\|_s^2+\|D_{k,\ScaledRadius}\mathcal H\phi\|_s^2\right).
 \label{engin:visc-explicit}
\end{equation}
The bound extends from smooth regular modes to their form closure.
\end{proposition}

\begin{lemma}[Logarithmic viscous form]\label{rw07:log}
With the parameters and boundary conditions of Proposition~\ref{rw07:coercive},
let $E$ denote the left-hand side of \eqref{engin:visc-explicit}.
Let $q=\log \ScaledRadius$, $q_b=\log B$, $z=J^2\ScaledRadius^2$ and $a=n^2/(n^2+z)$, and write dots for
$q$-derivatives. Let
\[
 Z=\ScaledRadius^{-1-s}(\phi'-n\phi/\ScaledRadius),\qquad \widetilde\phi=J^2\ScaledRadius^{-s}\phi,\qquad
 W=\ScaledRadius^{-s}T\phi,\qquad U=\ScaledRadius^{-s}\mathcal H\phi .
\]
Then we have
\begin{align*}
 W&=\dot Z+(n+s+2a)Z-(1+2a/n)\widetilde\phi,
 & U&=\dot Z+(n+s)Z-\widetilde\phi,\\
 \dot {\widetilde\phi}&=(n-s)\widetilde\phi+zZ, &\dot a&=-2a(1-a),
\end{align*}
and
\begin{equation}
 E=C_b|Z(q_b)|^2+\int_{-\infty}^{q_b}
 \left(|\ddot Z|^2+A|\dot Z|^2+P|Z|^2+Q|\widetilde\phi|^2-H\Re(Z\overline {\widetilde\phi})\right)dq ,
 \label{engin:visc-form}
\end{equation}
where
\begin{align*}
 A&=2[n^2+n(1+s)+s(1+2a)]+3z,\\
 P&=(n-s)(n+s)^2(n+s+2)+C_1z+3z^2,\\
 C_1&=3n^2+2n-4+6(n+1)s-5s^2
 +\frac{4sa}{n^2}[(n-s)^2-2n+2(n-1-s)a+4a^2],\\
 Q&=z+4s(1-a)+10(n-s)s^2,\\
 H&=-(2-6s+10s^2)z+8s^2(n+2)(n-s)/n\\
 &\hspace{12mm}+8s(1-a)[n-s+a+(4a^2-(2+4s)a+2s^2)/n],\\
 C_b&=2n^2(n+3+2s)+(3n+2+s)z_b+2(n+1)s^2\\
 &\hspace{12mm}+4a_b[n(1+3s)-s(1-s)]+4a_b^2(n+1+4s).
\end{align*}
\end{lemma}
\begin{proof}
\emph{Step 1. The first-order system.} We write $\phi=\ScaledRadius^n A(\ScaledRadius^2)$ and $D_n=\partial_{\ScaledRadius}-n/\ScaledRadius$. Then
\[
 D_n(\ScaledRadius^n)=0,\qquad D_n\phi=2\ScaledRadius^{n+1}A'(\ScaledRadius^2),\qquad
 Z=2\ScaledRadius^{n-s}A'(\ScaledRadius^2).
\]
In particular, $Z$ and $\widetilde\phi$ are $O(\ScaledRadius^{n-s})$ at zero, with the same
bound after any fixed number of derivatives in $q=\log \ScaledRadius$.
By $dq=d\ScaledRadius/\ScaledRadius$, for $g=\ScaledRadius^s G(q)$, we have
\[
 \int_0^B (|g'|^2+k^2|g|^2)\ScaledRadius^{1-2s}\,d\ScaledRadius
  =\int_{-\infty}^{q_b}
     \bigl(|\dot G+sG|^2+(n^2+z)|G|^2\bigr)\,dq .
\]

Factoring the angular part of $\mathcal H$, we get
\begin{align*}
 \mathcal H\phi
   &=\left(\partial_{\ScaledRadius}+\frac{n-1}{\ScaledRadius}\right)D_n\phi-J^2\phi,\\
 \ScaledRadius^{-s}\mathcal H\phi
   &=\ScaledRadius^{-s}\left(\partial_{\ScaledRadius}+\frac{n-1}{\ScaledRadius}\right)
              (\ScaledRadius^{1+s}Z)-\widetilde\phi
     =\dot Z+(n+s)Z-\widetilde\phi,\\
 \ScaledRadius^{-s}(T-\mathcal H)\phi
   &=2aZ+2n(a-1)\ScaledRadius^{-2-s}\phi
     =2aZ-2a\widetilde\phi/n ,
\end{align*}
where the last equality uses $1-a=az/n^2$. By
$\ScaledRadius\phi'=n\phi+\ScaledRadius^{2+s}Z$, we have
$\dot {\widetilde\phi}=(n-s)\widetilde\phi+zZ$. In particular, $W=O(\ScaledRadius^{n-s})$.
At $q_b$, by the two wall conditions, we have $W=\widetilde\phi=0$ and
$\dot Z=-(n+s+2a)Z$.

\emph{Step 2. The form in terms of $W$.} Expanding the two operators and using $\ScaledRadius\partial_{\ScaledRadius} a=-2a(1-a)$, we get
\begin{align*}
 T\mathcal H\phi={}&(\partial_{\ScaledRadius}^2-\ScaledRadius^{-1}\partial_{\ScaledRadius}-J^2
    +[-n(n-2)+4a(3-2a)]\ScaledRadius^{-2})T\phi\\
 &-8(n+2a-a^2)\ScaledRadius^{-3}(\phi'-n\phi/\ScaledRadius)
       +4n(1-a)(n+4-2a)\ScaledRadius^{-4}\phi .
\end{align*}
In the logarithmic coordinate, this gives
\[
 -E=\int\left[-|\dot W|^2+V|W|^2+
       \Re\big( (-8b_1 Z+b_2 \widetilde\phi)\overline W\big)\right]dq ,
\]
where $V=-n(n-2)+4a(3-2a)-2s+s^2-z$,
$b_1=n+2a-a^2$ and $b_2=4a(n+4-2a)/n$.

\emph{Step 3. The coefficients.} Let $c=n+s+2a$, $d_1=1+2a/n$, $a_1=n-s$,
$u_1=\dot c-d_1z$, $v_1=\dot d_1+a_1d_1$ and
$h_1=2(cv_1-a_1v_1-\dot v_1)-2Vd_1+b_2$.
We substitute $W=\dot Z+cZ-d_1\widetilde\phi$ and
$\dot W=\ddot Z+c\dot Z+u_1Z-v_1\widetilde\phi$. Let $[F]=F(q_b)-F(-\infty)$, and let $g$ be a real coefficient. Integrating by parts, we have
\begin{align*}
 2\Re\int g\ddot Z\,\overline{\dot Z}
   &=[g|\dot Z|^2]-\int\dot g|\dot Z|^2,\\
 2\Re\int g\ddot Z\,\overline Z
   &=[2g\Re(\dot Z\overline Z)-\dot g|Z|^2]
        +\int(\ddot g|Z|^2-2g|\dot Z|^2),\\
 \Re\int g\ddot Z\,\overline {\widetilde\phi}
   &=[g\Re(\dot Z\overline {\widetilde\phi})]-
       \Re\int\dot Z\big((\dot g+a_1g)\overline {\widetilde\phi}+gz\overline Z\big),\\
 \Re\int g\dot Z\,\overline {\widetilde\phi}
   &=[g\Re(Z\overline {\widetilde\phi})]-
       \int\big((\dot g+a_1g)\Re(Z\overline {\widetilde\phi})+gz|Z|^2\big).
\end{align*}
At $q_b$, we use $\widetilde\phi(q_b)=0$ and $\dot Z(q_b)=-c(q_b)Z(q_b)$.
To collect the terms with $|\widetilde\phi|^2$, we add $[f|\widetilde\phi|^2]=0$ to $-E$, where
\[
 f=n+1-2(4-n)a/n-4(3-2n)a^2/n^2+8a^3/n^2-5s^2 .
\]
Then the coefficients of $|\dot Z|^2$, $|Z|^2$, $|\widetilde\phi|^2$ and $\Re(Z\overline {\widetilde\phi})$ and the
boundary term in $-E$ are, respectively,
\begin{align*}
 -A={}&-c^2+\dot c+2u_1+V,\\
 -P={}&-u_1^2-\ddot u_1+(v_1z)^{\cdot}+(cu_1)^{\cdot}
            +Vc^2-(Vc)^{\cdot}+4\dot b_1-8b_1c-h_1z,\\
 -Q={}&-v_1^2+Vd_1^2-b_2d_1+\dot f+2a_1f,\\
 H={}&2u_1v_1-2Vcd_1+8b_1d_1+b_2c-\dot h_1-a_1h_1+2fz,\\
 -C_b={}&[c(V-c^2+u_1)+\dot u_1-v_1z-4b_1]_{q_b} .
\end{align*}
Substituting $z=n^2(a^{-1}-1)$ and $\dot a=-2a(1-a)$, we obtain the formulas in the lemma.
\end{proof}

\begin{lemma}[Pointwise positivity of the coefficients]\label{rw07:positive}
For $n\ge1$, $0\le s<1$, $0<a\le1$ and $z=n^2(a^{-1}-1)$, the coefficients in
Lemma~\ref{rw07:log} satisfy
\begin{gather*}
 C_b\ge0,\qquad A\ge n^2+z,\qquad
 P\ge(1-s)n^4+3z^2,\qquad Q\ge z,\\
 |H|\le(6/\sqrt{10})\sqrt{PQ}.
\end{gather*}
\end{lemma}
\begin{proof}
\emph{Step 1. The polynomials.} We claim that $C_1\ge0$ and $5H^2\le18PQ$. Let
\[
 S_1=n^2 C_1,\qquad S_2=a^3n^2(18PQ-5H^2),\qquad z=n^2(a^{-1}-1),
\]
and let $x=n-1$. We expand $S_1$ and $S_2$ in powers of $x$ and in the tensor Bernstein basis on
$0\le a,s\le1$. The following table gives the least coefficient for each degree in $x$ and,
for $S_2$, the number of strictly positive coefficients out of 80.
\[
\begin{array}{c|rrrrrrrrr}
 h&0&1&2&3&4&5&6&7&8\\\hline
 \min S_1&0&10&20&14&3& & & & \\
 \min S_2&0&0&0&0&0&0&0&0&0\\
 \#(S_2>0)&74&76&77&78&78&78&78&78&72
\end{array}.
\]
The table can be computed as follows from the formulas of Lemma~\ref{rw07:log}. With
$S=\sum b_{ijk}a^i n^j s^k$, we take $(p,q)=(3,3)$ for $S_1$ and $(9,7)$ for $S_2$.
For $h=0,\ldots,\deg_n S$, $u=0,\ldots,p$ and $v=0,\ldots,q$, let
\[
 c_{huv}=\sum_{i=0}^u\sum_{k=0}^v\sum_{j=h}^{\deg_n S}
 b_{ijk}\binom{j}{h}\frac{\binom{u}{i}}{\binom{p}{i}}
                        \frac{\binom{v}{k}}{\binom{q}{k}}.
\]
The first two rows of the table give the minima over $u,v$. The formula for $c_{huv}$ follows from
the binomial expansion $n^j=(1+x)^j$ and the identity
\[
 a^i=\sum_{u=i}^p\frac{\binom ui}{\binom pi}\binom pu a^u(1-a)^{p-u}
     =a^i\sum_{u=i}^p\binom{p-i}{u-i}a^{u-i}(1-a)^{p-u}.
\]
The same formula with $(a,i,p,u)$ replaced by $(s,k,q,v)$ gives the second factor.

\emph{Step 2. Conclusion.} Since all functions of the basis are nonnegative on $0\le a,s\le1$, the claim follows, and we get
\[
 P|Z|^2+Q|\widetilde\phi|^2-H\Re(Z\overline {\widetilde\phi})
 \ge (1-3/\sqrt{10})(P|Z|^2+Q|\widetilde\phi|^2).
\]
The four lower bounds in the lemma follow from the explicit formulas for the
coefficients, where we use $(n-s)(n+s)^2(n+s+2)\ge(1-s)n^4$ for $P$.
\end{proof}
The accompanying script \path{Hagen-Poiseuille-checks.py} computes the five coefficient identities and all the Bernstein coefficients above using rational arithmetic.

\begin{proof}[Proof of Proposition~\ref{rw07:coercive}]
By Lemmas~\ref{rw07:log} and~\ref{rw07:positive}, we have
\[
 (1-3/\sqrt{10})N\le E,\qquad
 N=\int\!\bigl(|\ddot Z|^2+(n^2+z)|\dot Z|^2+
 [(1-s)n^4+3z^2]|Z|^2+z|\widetilde\phi|^2\bigr)\,dq .
\]
Taking the $L^2$ norm of $\dot {\widetilde\phi}-(n-s)\widetilde\phi=zZ$ and using $\widetilde\phi=0$ at both endpoints, we get
\[
 \|\dot {\widetilde\phi}\|_2^2+(n-s)^2\|\widetilde\phi\|_2^2=\|zZ\|_2^2.
\]
For $G=W$ or $G=U$, we write $G=\dot Z+c_GZ-d_G\widetilde\phi$ as above, where
$|c_G|\le4n$, $|d_G|\le3$, $|\dot c_G|\le1$ and $|\dot d_G|\le1$, uniformly. By the triangle inequality for $G$ and
$\dot G=\ddot Z+c_G\dot Z+\dot c_GZ-d_G\dot {\widetilde\phi}-\dot d_G\widetilde\phi$,
$n-s\ge(1-s)n$ and $2n^2z\le n^4+z^2$, we obtain
\[
 \|\dot G\|_2^2\le 110(1-s)^{-2}N,\quad
 n^2\|G\|_2^2\le60(1-s)^{-2}N,\quad
 \|\sqrt z G\|_2^2\le65(1-s)^{-2}N .
\]
Since $\|D_{k,\ScaledRadius}(\ScaledRadius^s G)\|_s^2=\|\dot G+sG\|_2^2+n^2\|G\|_2^2+\|\sqrt zG\|_2^2$,
applying the three bounds to $W$ and $U$, we obtain \eqref{engin:visc-explicit}.
\end{proof}
\subsection{Divergence sources and differentiable sources}
\begin{proposition}[Auxiliary estimate with ordinary sources]\label{rw07:ordinary}
Uniformly in \eqref{engin:range}, for $P\phi=j_1'+j_2+f$ with $f(B)=0$, we have
\begin{equation}
 \sqrt{tK}\,e(\phi)+t\|D_{k,\ScaledRadius} w\|_s
 \le C_{s,c_0}\bigl(\|(j_1,j_2/k)\|_s+\sqrt{tK}\,G_1(f)\bigr).
 \label{engin:ordinary}
\end{equation}
Moreover, $K e(\phi)\le C G_0(f)$ if $j_1=j_2=0$. The constants are uniform for
$\epsilon\le\epsilon(s,c_0)$ and fixed $1/2\le s<1$. The condition $f(B)=0$ is needed for
the smooth sources in the curvature correction below. No wall condition is imposed
on the flux $j_1$.
\end{proposition}

\begin{lemma}[Elliptic inversion of a divided flux]\label{detail:interior-flux-dual}
Assume \eqref{engin:range} and $1/2\le s<1$. Suppose that $\phi$ is regular at the axis, $T\phi=w$,
$\phi(B)=0$, and
$(1-\ScaledRadius^2+ib)w=J_1'+J_2$ in the sense of distributions on $(0,B)$.
Let $S=\|(J_1,J_2/k)\|_s$. If $\|D_{k,\ScaledRadius} w\|_s<\infty$, then
\begin{align}
 e(\phi)&\lesssim K^{-1/2}(S\|D_{k,\ScaledRadius} w\|_s)^{1/2}+S,\label{engin:sp1}\\
 e(\phi)&\lesssim R_{\mathrm{cut}}^{s+2}\|D_{k,\ScaledRadius} w\|_s/n^2+R_{\mathrm{cut}}^{s-2}S\qquad(R_{\mathrm{cut}}\ge1).
 \label{engin:sp2}
\end{align}
\end{lemma}
\begin{proof}
\emph{Step 1. Coercivity of $T$.} Integrating by parts and using
$2n^2J^2/(\kappa^4 k^2)=2\alpha^2(1-\alpha)/n^2\le8/27$, we get
\[
 -\Re(Tv,v)_*=\|D_{k,\ScaledRadius} v\|_*^2-\int_0^B
          \frac{2n^2J^2}{\kappa^4}|v|^2\ScaledRadius\,d\ScaledRadius
       \ge\frac{19}{27}\|D_{k,\ScaledRadius} v\|_*^2 .
\]

\emph{Step 2. The critical part.} Let $\chi$ be a cutoff equal to one near $\ScaledRadius=1$ and compactly supported in
a fixed annulus inside $(0,B)$. In the coordinate $y=\ScaledRadius^2-1$, let
$v=\chi w$. Let $H^{\pm1}_K$ be the spaces with the Fourier weights $(K^2+\eta^2)^{\pm1/2}$. By the divergence equation, we have
$\|v\|_{H^1_K}\lesssim\|D_{k,\ScaledRadius} w\|_s$ and
$\|(y-ib)v\|_{H^{-1}_K}\lesssim S$.
For $F=\widehat v$ and $H=\widehat{(y-ib)v}$, we have
\[
 H=i(F'-bF),\qquad (|F|^2)'=2b|F|^2+2\Re(-iH\overline F).
\]
Integrating from $\eta$ to $+\infty$ if $b\ge0$ and from
$-\infty$ to $\eta$ if $b<0$, we get
\begin{align*}
 |F(\eta)|^2&\le2\int|HF|\,d\xi
    \le2\|(y-ib)v\|_{H^{-1}_K}\|v\|_{H^1_K},\\
 \|v\|_{H^{-1}_K}^2&\le \|F\|_\infty^2
      \int_{\mathbb R}\frac{d\eta}{K^2+\eta^2}
      \le\frac{2\pi}{K}\|(y-ib)v\|_{H^{-1}_K}\|v\|_{H^1_K}.
\end{align*}

\emph{Step 3. The complementary part.} Let $z$ be a test function with $z(B)=0$ and $e(z)<\infty$, let
$m=(1-\chi)/(1-\ScaledRadius^2-ib)$, and let $v=mz$. By the divergence equation,
integrating by parts in $\ScaledRadius\,d\ScaledRadius$, we get
\begin{align*}
 (w,(1-\chi)z)_*
   &=-\int_0^B J_1(\overline{v'}+\bar v/\ScaledRadius)\ScaledRadius\,d\ScaledRadius
        +\int_0^B (J_2/k)\,k\bar v\,\ScaledRadius\,d\ScaledRadius,\\
 |(w,(1-\chi)z)_*|
   &\le C S\bigl(\|\ScaledRadius^sv'\|_*+\|\ScaledRadius^{s-1}v\|_*+\|\ScaledRadius^skv\|_*\bigr).
\end{align*}
On the support of $1-\chi$, we have $|1-\ScaledRadius^2|\gtrsim 1+\ScaledRadius^2$. By
$\ScaledRadius k\ge1$, we obtain
\[
 \ScaledRadius^s |m|+\ScaledRadius^s |m'|/k+\ScaledRadius^{s-1}|m|/k
 \lesssim \ScaledRadius^s/(1+\ScaledRadius^2)\lesssim1 .
\]
Therefore, $|(w,(1-\chi)z)_*|\le C S e(z)$.
For the critical part, we use $\ScaledRadius\,d\ScaledRadius=dy/2$ and multiply $z$ by a second cutoff
equal to one on $\operatorname{supp}\chi$.
The $H^1_K(dy)$ norm of the product is at most $C e(z)$, since $k\asymp K$
on its support. By Step~2, we obtain
\[
 |(w,z)_*|\lesssim
 \bigl[K^{-1/2}(S\|D_{k,\ScaledRadius} w\|_s)^{1/2}+S\bigr]e(z).
\]
Taking $z=\phi$ and using $T\phi=w$ and Step~1, we obtain
\eqref{engin:sp1}.

\emph{Step 4. Proof of \eqref{engin:sp2}.} Let $\chi_{R_{\mathrm{cut}}}(\ScaledRadius)=\chi_0(\ScaledRadius/R_{\mathrm{cut}})$, where
$\chi_0=1$ on $[0,2]$ and $\chi_0=0$ on $[3,\infty)$. On its support, we have
$\ScaledRadius^{s+2}\le(3R_{\mathrm{cut}})^{s+2}$, and therefore
\begin{align*}
 |(w,\chi_{R_{\mathrm{cut}}} z)_*|
 &\le (3R_{\mathrm{cut}})^{s+2}\|w/\ScaledRadius\|_s\|z/\ScaledRadius\|_*
 \le (3R_{\mathrm{cut}})^{s+2}n^{-2}\|D_{k,\ScaledRadius} w\|_s e(z).
\end{align*}
For $m_{R_{\mathrm{cut}}}=(1-\chi_{R_{\mathrm{cut}}})/(1-\ScaledRadius^2-ib)$, the quantity estimated in Step~3 is at most
$C \ScaledRadius^{s-2}\le C R_{\mathrm{cut}}^{s-2}$ on $\ScaledRadius\ge2R_{\mathrm{cut}}$, since
$|\chi_{R_{\mathrm{cut}}}'|/k\lesssim1$ on its transition interval. As in Step~3, we get
$|(w,(1-\chi_{R_{\mathrm{cut}}})z)_*|\le C R_{\mathrm{cut}}^{s-2}S e(z)$. Taking $z=\phi$, we obtain \eqref{engin:sp2}.
If $B\le2R_{\mathrm{cut}}$, the last integral vanishes.
\end{proof}

\begin{lemma}[Mass and elliptic inversion for divergence data]\label{rw07:weak}
Suppose that \eqref{engin:range} holds and that $P_0\phi=j_1'+j_2+g$ with the auxiliary
wall conditions. Let
\[
 d=t^{1/3},\quad N=\|w\|_s,\quad A=\|D_{k,\ScaledRadius}(w,u)\|_s,\quad
 Q=\|(j_1,j_2/k)\|_s,\quad a=\|g\|_s .
\]
Then \eqref{engin:weakmass} holds for $s=0$ and for $1/2\le s<1$.
If $g=0$ and $1/2\le s<1$, then \eqref{engin:weak0} also holds.
\end{lemma}
\begin{proof}
\emph{Step 1. The real part.} Let $\omega=\ScaledRadius^{1-2s}$ and $V=1-\ScaledRadius^2$. For real $\chi$, integrating by parts, we have
\begin{align*}
 \langle Tu,\chi w\rangle_s
 &=-\int\!\big[u'(\chi\bar w'+\chi'\bar w)+k^2u\chi\bar w
       +(2-2s-2\alpha)\ScaledRadius^{-1}u'\chi\bar w\big]\omega\,d\ScaledRadius,\\
 \langle j_1'+j_2,\chi w\rangle_s
 &=-\int j_1\big(\chi\bar w'+\chi'\bar w+
       (1-2s)\ScaledRadius^{-1}\chi\bar w\big)\omega\,d\ScaledRadius
       +\int j_2\chi\bar w\,\omega\,d\ScaledRadius.
\end{align*}
The wall term vanishes since $w(B)=0$. To avoid taking a trace of
$j_1$ at the axis, insert a cutoff rising from zero to one on
$I_h=(h,2h)$ with derivative bounded by $C/\ScaledRadius$. Since
$1/\ScaledRadius\le k$, the terms containing this derivative are bounded by
\[
 C\|\chi\|_\infty
 \big(\|u'\|_{s,I_h}+\|j_1\|_{s,I_h}\big)\|kw\|_{s,I_h}
 \longrightarrow0 \qquad(h\downarrow0).
\]
Taking the real part with $\chi=1$ and using Proposition~\ref{rw07:coercive}, we get
\begin{equation}\label{detail:interior-real-div}
 t A^2\lesssim QA+aN+|b|N^2.
\end{equation}

\emph{Step 2. The imaginary part.} We choose $\chi$ with $|\chi|\le1$, $\chi V\ge0$,
$\chi=\operatorname{sgn} V$ outside $I=\{|\ScaledRadius-1|<c d\}$ and
$\|\chi'\|_\infty\le C/d$, where $c=c(c_0)$ is such that $I$ stays inside a fixed
interior annulus. On this annulus, the measure is comparable to $d\ScaledRadius$ and $k\gtrsim1$.
For a fixed cutoff $\psi$ with $\psi=1$ on $I$, we have
\[
 \|w\|_{s,I}^2\lesssim d\|\psi w\|_\infty^2
 \le 2Cd\|\psi w\|_2\|(\psi w)'\|_2\lesssim dNA.
\]
By $|V|\gtrsim d$ on $I^c$, $\ScaledRadius^{-1}\le k$ and the two identities of Step~1, we obtain
\begin{align*}
 dN^2
 &\lesssim d^2NA+\int\chi V|w|^2\omega\,d\ScaledRadius\\
 &\lesssim d^2NA+tA(A+d^{-1}N)+Q(A+d^{-1}N)+aN .
\end{align*}
Let $M_A=dA$ and $H=a/d+Q/d^2$. Since $t=d^3$, dividing the last
estimate and \eqref{detail:interior-real-div} by $d$, we get
\[
 N^2\lesssim NM_A+M_A^2+H(N+M_A),\qquad
 M_A^2\lesssim H(N+M_A)+(|b|/d)N^2 .
\]
The first inequality gives $N\lesssim M_A+H$. By
$|b|/d\le\epsilon\sqrt d$ and Young's inequality in the second, we obtain
\begin{equation}
 N+dA\lesssim a/d+Q/d^2 .\label{engin:weakmass}
\end{equation}
These computations include $s=0$.

\emph{Step 3. The case $g=0$.} We move $tTu$ to the divergence source, where the norm of its flux pair is at most $CtA$.
Thus, $(1-\ScaledRadius^2+ib)w=J_1'+J_2$ with $S=\|(J_1,J_2/k)\|_s\lesssim Q$, and
$\|D_{k,\ScaledRadius} w\|_s\lesssim Q/t$. By Lemma~\ref{detail:interior-flux-dual}, we obtain
\begin{equation}
 M_s e(\phi)+t\|D_{k,\ScaledRadius} w\|_s\lesssim Q,\qquad
 M_s=\sqrt{tK}\,(1+tn^3)^{1/2}(1+tn^2)^{-1/2-s/4}.\label{engin:weak0}
\end{equation}
Indeed, if $tn^3\le1$, then $tK^3\lesssim1$, and \eqref{engin:sp1} suffices. If $tn^3>1$, then $J\le n$ and
$K\asymp n$, and \eqref{engin:sp2} with $R_{\mathrm{cut}}=(1+tn^2)^{1/4}$ gives the bound, since
$M_s\asymp tn^2/R_{\mathrm{cut}}^{s+2}$. For $z=tn^2\le n^2$ we have
\[
 \frac{M_s^2}{tK}=\frac{1+nz}{(1+z)^{1+s/2}}
 \gtrsim_s\begin{cases}1,&z\le1,\\ nz^{-s/2}\ge n^{1-s},&z>1.\end{cases}
\]
In particular $M_s\gtrsim\sqrt{tK}$ uniformly in both cases.
\end{proof}

\begin{lemma}[Auxiliary inverse for differentiable data]\label{rw07:smooth}
Under \eqref{engin:range}, suppose that $P_0\phi=f$, $f(B)=0$ and
$\phi(B)=T\phi(B)=0$. For $1/2\le s<1$, we have
\begin{equation}
 e(P_0^{-1}f)\lesssim \min\{G_0(f)/K,G_1(f)\},\qquad
 t\|D_{k,\ScaledRadius} T P_0^{-1}f\|_s\lesssim\sqrt{tK}\,G_1(f).\label{engin:smooth0}
\end{equation}
\end{lemma}
\begin{proof}
\emph{Step 1. The critical part for $tn^3\le1$.} We write a source supported in the fixed critical annulus as
$g(y)$ with $y=\ScaledRadius^2-1$, and solve
$-4t v_{yy}+tK^2v-i\tau(y-ib)v=g$ on the line. With $\xi=\tau\eta$, $F(\xi)=\widehat v(\tau\xi)$ and $G(\xi)=\widehat g(\tau\xi)$, we have
\begin{align*}
 F'+(4t\xi^2+tK^2-\tau b)F&=G,\\
 F(\xi)&=\int_{-\infty}^\xi
 e^{-4t\int_\zeta^\xi q^2dq-(tK^2-\tau b)(\xi-\zeta)}G(\zeta)\,d\zeta.
\end{align*}
For $h=\xi-\zeta\ge0$, we have $\int_\zeta^\xi q^2dq\ge h^3/12$ and
$\sup_{h\ge0}(|b|h-th^3/3)\lesssim |b|^{3/2}t^{-1/2}\lesssim1$. Therefore,
\[
 \|F\|_\infty\lesssim\|G\|_1\lesssim K^{-1/2}\|g\|_{H^1_K},
 \qquad \|v\|_{H^{-1}_K}\lesssim K^{-1}\|g\|_{H^1_K}.
\]
Taking the real part of the equation, we get
\begin{align*}
 t\|v\|_{H^1_K}^2
 &\lesssim\|v\|_{H^{-1}_K}\|g\|_{H^1_K}
         +|b|\|v\|_{H^{-1}_K}\|v\|_{H^1_K}\\
 &\le \tfrac12 t\|v\|_{H^1_K}^2+
 C(K^{-1}+|b|^2t^{-1}K^{-2})\|g\|_{H^1_K}^2 .
\end{align*}
Since $|b|^2/t\le\epsilon^2$ and $K\ge1$, we obtain
$\|v\|_{H^1_K}\lesssim(tK)^{-1/2}\|g\|_{H^1_K}$.
We multiply $v$ by a cutoff supported in a larger annulus and invert $T$ to obtain an approximate solution $\phi_a$,
whose elliptic energy is bounded by the $H^{-1}_K$ estimate. Since the potential is exact, the error consists of three parts: the error in the principal coefficient, which we write as a divergence, the terms with derivatives of the cutoff,
and the difference $tT(\mathcal H-T)\phi_a$. By \eqref{engin:visc} and one
integration by parts, we have $\|D_{k,\ScaledRadius}\mathcal H\phi_a\|_s\lesssim\|D_{k,\ScaledRadius} T\phi_a\|_s$. Therefore, all flux norms are at most $Ct\|v\|_{H^1_K}$.
Applying \eqref{engin:weak0} to this residual and using
$\|g\|_{H^1_K}\lesssim\min(G_0,KG_1)$ on the annulus, we obtain \eqref{engin:smooth0} for the critical part.

\emph{Step 2. The complementary part for $tn^3\le1$.} For the complementary source $f_o$, let $D_0=tk^2+i\tau(1-\ScaledRadius^2+ib)$,
$w_a=f_o/D_0$ on $\operatorname{supp} f_o$ and $w_a=0$ elsewhere.
We solve $T\phi_a=w_a$ with Dirichlet data. Then $w_a(B)=0$. On
$\operatorname{supp} f_o$, $|1-\ScaledRadius^2|\gtrsim1+\ScaledRadius^2$,
so $|D_0|\gtrsim tn^2/\ScaledRadius^2+1+\ScaledRadius^2$ and
$|D_0'|\lesssim |D_0|/\ScaledRadius$.
Since $|D_0|k^2\gtrsim K^2$ and $\kappa/(|D_0|k^2)\lesssim1$, by the elliptic energy estimate, we get
$e(\phi_a)\lesssim\min(G_0/K^2,G_1)$. The residual is a divergence source with flux norm at most $Ct\|D_{k,\ScaledRadius} w_a\|_s$, including the term $tk^2w_a$ which comes from the denominator. This norm is bounded by the multiplier estimates
\begin{align*}
 \sqrt{t/K}\sup_{\ScaledRadius}\frac{(n+J\ScaledRadius)\ScaledRadius^{-s}}{tn^2/\ScaledRadius^2+1+\ScaledRadius^2}
 &\lesssim (tn^2)^{(1-s)/2}/\sqrt K+\sqrt t\,J/\sqrt K\lesssim1,\\
 \sqrt{tK}\sup_{\ScaledRadius}\frac{\ScaledRadius^{-1/2}}{tn^2/\ScaledRadius^2+1+\ScaledRadius^2}
 &\lesssim t^{1/4}\sqrt{K/n}\lesssim1.
\end{align*}
Here the first inequality uses $\ScaledRadius^{-s}/(1+tn^2/\ScaledRadius^2)\lesssim(tn^2)^{-s/2}$, and the
second uses $K\lesssim t^{-1/3}$. For the bound with $G_0/K$, we apply
\eqref{engin:weak0} with the exponent $1/2$, since $e$ is measured in $\ScaledRadius\,d\ScaledRadius$. Thus, the estimate is uniform for sources concentrated near the axis.

\emph{Step 3. The case $tn^3\ge1$.} Let $R_{\mathrm{cut}}$ be as in the proof of Lemma~\ref{rw07:weak}. Then $JR_{\mathrm{cut}}\lesssim n$. Indeed, for $tn^2\ge1$, we have
$JR_{\mathrm{cut}}/n\lesssim t^{-1/12}n^{-1/2}$ and $n\ge t^{-1/3}$.
On $\ScaledRadius<3R_{\mathrm{cut}}$, we take $f$ as the component of order zero of the divergence source, whose flux norm is at most
$CR_{\mathrm{cut}}^{2-s}\min(G_1/n,G_0/n^2)$. Indeed,
$\ScaledRadius^{-s}k^{-2}\le \ScaledRadius^{2-s}/n^2$ and $\kappa\lesssim n$ there. To apply \eqref{engin:weak0}, use
\[
 \frac{R_{\mathrm{cut}}^{2-s}}{nM_s}\asymp
 \frac{R_{\mathrm{cut}}^4}{tn^3}\lesssim1,\qquad
 \frac{R_{\mathrm{cut}}^{2-s}}{n\sqrt{tK}}
 \lesssim \frac{R_{\mathrm{cut}}^2}{\sqrt{tn^3}}\lesssim1,
\]
since $R_{\mathrm{cut}}^4=1+tn^2\le2tn^3$. This covers the whole interval if $B\le2R_{\mathrm{cut}}$. On $\ScaledRadius>2R_{\mathrm{cut}}$, we use $f_o/D_0$ as in Step~2. In this case, $|D_0|\gtrsim \ScaledRadius^2$,
$e(\phi_a)\lesssim\min(G_1/n,G_0/n^2)$, and
$\|D_{k,\ScaledRadius} w_a\|_s\lesssim R_{\mathrm{cut}}^{-s-2}\min(nG_1,G_0)$ by $JR_{\mathrm{cut}}\lesssim n$. Applying \eqref{engin:weak0} to the residual, we obtain the same bounds for the correction.
\end{proof}

\begin{lemma}[Finite-energy kernel of the limiting Rayleigh equation]\label{rw07:rayleigh}
Let $n\ge1$, $J\ge0$ and $1<B\le\infty$. Suppose that $\phi$ has finite
elliptic energy on $(0,B)$, vanishes at $1$ and at a finite $B$, and
satisfies $(1-\ScaledRadius^2)T\phi+4\alpha\phi=0$ separately on $(0,1)$ and $(1,B)$.
Then $\phi=0$.
\end{lemma}
\begin{proof}
\emph{Step 1. The equation for $v$.} Let $\CriticalCoordinate=1-\ScaledRadius^2$, $m=\ScaledRadius/\kappa^2$ and $v=\phi/\CriticalCoordinate$. By
$T=m^{-1}\partial_{\ScaledRadius}(m\partial_{\ScaledRadius})-k^2$ and
$(T+k^2)\CriticalCoordinate=-4\alpha$, we have
\[
 (m\CriticalCoordinate^2v')'=mk^2\CriticalCoordinate^2v .
\]
Indeed, $\CriticalCoordinate'=-2\ScaledRadius$ and $m'/m=(2\alpha-1)/\ScaledRadius$ give
$\CriticalCoordinate''+(m'/m)\CriticalCoordinate'=-4\alpha$. Substituting $\phi=\CriticalCoordinate v$, the term $-4\alpha \CriticalCoordinate v$ cancels the curvature term $4\alpha \CriticalCoordinate v$, and the remaining terms with derivatives of $v$ are $m^{-1}(m\CriticalCoordinate^2v')'$.

\emph{Step 2. The behavior at $\ScaledRadius=1$.} Let $0<\delta<\min(1/2,B-1)$, or $0<\delta<1/2$ if $B=\infty$.
On $1-\delta<\ScaledRadius<1+\delta$, we have $|\CriticalCoordinate|=|1-\ScaledRadius|(1+\ScaledRadius)\asymp |1-\ScaledRadius|$.
Since $\phi(1)=0$, by the one-dimensional Hardy inequality on each half interval, we have
\[
 \int_{1-\delta}^{1+\delta}|v|^2\,d\ScaledRadius
 \lesssim\int_{1-\delta}^{1+\delta}\frac{|\phi(\ScaledRadius)|^2}{|\ScaledRadius-1|^2}\,d\ScaledRadius
 \le 4\int_{1-\delta}^{1+\delta}|\phi'|^2\,d\ScaledRadius .
\]
Therefore, $\phi''=-4\alpha v-(m'/m)\phi'+k^2\phi\in L^2$ separately on the two intervals.
The one-sided traces of $\phi'$ are bounded, and $|\phi(\ScaledRadius)|\lesssim |\ScaledRadius-1|$ on each side.
In particular, $v$ is bounded and $\CriticalCoordinate^2v'=\CriticalCoordinate\phi'-\CriticalCoordinate'\phi\to0$ as $\ScaledRadius\to1^\pm$.

\emph{Step 3. Conclusion.} For a real cutoff $\eta$, taking the inner product of the equation on either side with
$\eta^2v$, we get
\[
 \int m\CriticalCoordinate^2\eta^2(|v'|^2+k^2|v|^2)\,d\ScaledRadius
 \le 4\int m|\eta'|^2|\phi|^2\,d\ScaledRadius.
\]
At a finite wall, we have $v=0$. At the axis, we choose $\eta$ with $\eta'$ supported in $(a,2a)$, and, for $B=\infty$, also in $(A,2A)$, with $|\ScaledRadius\eta'|\le C$. Since $\kappa\ge n\ge1$ and $k\ge \ScaledRadius^{-1}$, by the finite energy, we have
\[
 \int m|\eta'|^2|\phi|^2\,d\ScaledRadius
 \lesssim\Big(\int_a^{2a}+\int_A^{2A}\Big)k^2|\phi|^2 \ScaledRadius\,d\ScaledRadius\longrightarrow0
 \quad (a\downarrow0,\ A\uparrow\infty),
\]
where the second integral is omitted if $B<\infty$.
Therefore, $v=0$ on both intervals.
\end{proof}

\begin{lemma}[Curvature at bounded critical frequency]\label{rw07:curvature}
Fix $K_*\ge1$. Under \eqref{engin:range} and the auxiliary wall conditions,
there is an $\epsilon=\epsilon(K_*,c_0)>0$ for which
\begin{equation}
 e(\phi)\le C_{K_*,c_0}G_0(f),\qquad P\phi=f,
 \quad f(B)=0,\quad K\le K_* .\label{engin:smallK}
\end{equation}
The constant is uniform as $B\to\infty$ and $J\to0$.
\end{lemma}
\begin{proof}
\emph{Step 1. The energy inequality.} Suppose that the estimate fails for every positive strip width. After normalization, there are solutions with
$e(\phi_j)=1$, $G_0(f_j)\to0$ and $\epsilon_j\to0$.
Passing to a subsequence, we assume that $n$ and $\tau$ are fixed and that $J$, $t$ and $B^{-1}$ converge.
In the inner product with the measure $\ScaledRadius\,d\ScaledRadius$, $(\alpha\phi,w)_*$ is real, since $T$ is self-adjoint in
$\ScaledRadius\kappa^{-2}d\ScaledRadius$. Let $A_*=\|D_{k,\ScaledRadius}(w,u)\|_*$. Integrating by parts and using $f(B)=w(B)=0$, we get
\begin{align*}
 |(f,w)_*|&\lesssim G_0(f)e,& \|w\|_*^2&\lesssim e A_*,\\
 t A_*^2&\lesssim G_0(f)e+|b|e A_*,
 & |b|e A_*&\le c\,t A_*^2+C_c\epsilon_j^2 e^2 .
\end{align*}
Taking $c$ small enough, we obtain
\begin{equation}
 t\|D_{k,\ScaledRadius}(w,u)\|_*^2\lesssim G_0(f)e+\epsilon_j^2e^2=o(1).\label{engin:smallenergy}
\end{equation}
On compact subintervals away from the axis, $\phi_j$ converges uniformly along a
subsequence, and the limit $\phi_*$ has finite energy. If the limiting wall is finite, we extend $\phi_j$ by zero across each wall before taking the limit, which preserves the zero boundary trace.

\emph{Step 2. The case of $t$ bounded below.} By \eqref{engin:smallenergy}, $w_j\to0$ locally in
$L^2(\ScaledRadius\,d\ScaledRadius)$, including at the axis, since $k\ge n/\ScaledRadius$. Therefore, $T\phi_*=0$, whose only
finite-energy solution with the limiting boundary conditions is zero. If the limiting wall is at infinity, this
follows by using cutoffs and $\phi_*/\ScaledRadius\in L^2(\ScaledRadius\,d\ScaledRadius)$.

\emph{Step 3. The case $t\to0$: the critical layer.} Let $S=f-4i\tau\alpha\phi$, so that $G_0(S)\le C$ and $S(B)=0$.
We first prove that
$\|w\|_*\lesssim d^{-1/2}$. Let
$w_a=\eta_d S/[i\tau(1-\ScaledRadius^2+ib)]$, where $\eta_d=0$ for $|1-\ScaledRadius^2|<d/4$ and
$\eta_d=1$ for $|1-\ScaledRadius^2|>d/2$. On the fixed annulus, $S$ is uniformly bounded by the
one-dimensional Sobolev embedding, and away from it, we use $k\ge n/\ScaledRadius$ and the quadratic
growth of $|1-\ScaledRadius^2|$ at infinity. Therefore,
$\|w_a\|_*+d\|D_{k,\ScaledRadius} w_a\|_*\lesssim d^{-1/2}$. The remaining ordinary source has size
$O(\sqrt d)$, and by
\eqref{engin:visc}, the viscous divergence error has size $O(d^{3/2})$. By \eqref{engin:weakmass}, we obtain the claim. For $I_d=\{|1-\ScaledRadius^2|<2d\}$, by the one-dimensional interpolation on a fixed
annulus and \eqref{engin:smallenergy}, we get
\[
 d\|w\|_{*,I_d}^2\lesssim d^2\|w\|_*(\|w\|_*+\|w'\|_*)
 \lesssim d^2 d^{-1/2}\bigl(d^{-1/2}+o(d^{-3/2})\bigr)=o(1).
\]
Taking the inner product of the equation with a smooth function of integral one and width $d$ centered at $1$, we get $S(1)\to0$, since the potential term is bounded by
$C\sqrt d\|w\|_{*,I_d}$ and the viscous term by $Ct d^{-3/2}\|D_{k,\ScaledRadius} u\|_*=o(1)$.
In particular, $\phi_*(1)=0$.

\emph{Step 4. The case $t\to0$: the limit of $w_j$.} We claim that, in the local energy dual, $w_j$ converges
strongly to $-4\alpha_*\phi_* /(1-\ScaledRadius^2)$. We test on functions $v$ supported in a fixed bounded interval, with $e(v)\le1$ and $v(B_j)=0$ if the interval reaches the moving wall. The integral of $w_j\bar v$ over $I_d$ is $o(1)$,
uniformly in $v$. Outside $I_d$, taking the inner product with
$\eta_d v/\overline{i\tau(1-\ScaledRadius^2+ib)}$, we get a viscous error $o(1)$ by the same
bound with $d^{-3/2}$. In $|1-\ScaledRadius^2|<h$, we subtract the critical value of the product of $S$,
$v$ and the Jacobian. The difference is $O(\sqrt{|1-\ScaledRadius^2|})$, and its integral is $O(\sqrt h)$. The term with the critical value is
$O(|S(1)|)$. Indeed, writing $Y=1-\ScaledRadius^2$ and choosing $\eta_d$ even in $Y$, we have
\[
 \frac1{i\tau(Y+ib)}=-\tau\,\frac{b+iY}{Y^2+b^2},\qquad
 \int_{-h}^{h}\frac{\eta_d Y}{Y^2+b^2}\,dY=0,\qquad
 \int_{-h}^{h}\frac{\eta_d |b|}{Y^2+b^2}\,dY\le\pi .
\]
For $b=0$ the integrands are defined to be zero where $\eta_d=0$.
Outside this interval, we use Rellich's theorem and, near the
axis, $\int_0^a|\phi_j|^2\ScaledRadius\,d\ScaledRadius\le a^2\int_0^a|\phi_j|^2d\ScaledRadius/\ScaledRadius$. Letting $h\to0$, we obtain
the claim.

Therefore, $\phi_*$ satisfies the Rayleigh equation of
Lemma~\ref{rw07:rayleigh} with $\phi_*(1)=0$ and the limiting endpoint
conditions, and we get $\phi_*=0$.

\emph{Step 5. Convergence on the whole interval.} Taking the inner product with a fixed
cutoff squared times $\phi_j$ and using the local dual convergence (or
$w_j\to0$ if $t$ is bounded below), we obtain the strong convergence of the energy on compact intervals. The cutoffs can
be taken equal to one at the axis and at a finite wall, since $\phi_j$ vanishes there.
For $B_j\to\infty$, let $\zeta=0$ on $\ScaledRadius<2$ and $\zeta=1$ on $\ScaledRadius>3$. We take the inner product of
\[
 w+\frac{4\alpha\phi}{1-\ScaledRadius^2+ib}=\frac{f+tTu}{i\tau(1-\ScaledRadius^2+ib)}
\]
with $-\zeta^2\phi$ in $\ScaledRadius\,d\ScaledRadius$. On its support, the real part of $(1-\ScaledRadius^2+ib)^{-1}$ is negative. The error of order zero from $T$ is controlled by the coercivity of $T$
and the local convergence on $2<\ScaledRadius<3$. Since $|1-\ScaledRadius^2|\gtrsim \ScaledRadius^2$, the right-hand side is $O(G_0(f)e+t\|D_{k,\ScaledRadius} u\|_*e)=o(1)$. Therefore, the energy also tends to zero on $\ScaledRadius>3$, which contradicts
$e(\phi_j)=1$. This proves \eqref{engin:smallK}.
\end{proof}

\begin{proof}[Proof of Proposition~\ref{rw07:ordinary}]
\emph{Step 1. The estimate.} The inverse of $P_0$ used here exists by
Step~2 below, which for $P_0$ requires only the zero-source case of the
divergence estimate. For large $K$, we use $G_0(\alpha\phi)\lesssim e(\phi)$ in
Lemma~\ref{rw07:smooth}. The curvature correction $z=P_0^{-1}(4i\tau\alpha\phi)$
satisfies $e(z)\le (C/K)e(\phi)$. Taking $K_*\ge 2C$, we obtain the bound for $e(\phi)$ if $K\ge K_*$, and
we use \eqref{engin:smooth0} again for $t\|D_{k,\ScaledRadius} Tz\|_s$.
For $K\le K_*$, we write
\[
 P_0\phi_0=j_1'+j_2+f,\qquad z=\phi-\phi_0,\qquad
 Pz=-4i\tau\alpha\phi_0 .
\]
By Lemma~\ref{rw07:curvature}, we have $e(z)\lesssim e(\phi_0)$. Since
$P_0z=-4i\tau\alpha(\phi_0+z)$ and this source vanishes at the wall,
by Lemmas~\ref{rw07:weak} and~\ref{rw07:smooth}, we obtain \eqref{engin:ordinary}.
If only the smooth source is present, the same estimates give $Ke(\phi)\lesssim G_0(f)$.

\emph{Step 2. Existence.} For fixed parameters, the pure viscous operator is invertible. Indeed, we prescribe
$u(B)$, solve for $u$, and invert $\mathcal H$ by its representation with the Dirichlet
Laplacian. The condition $w(B)=0$ determines the free
constant, since a vanishing coefficient would contradict \eqref{engin:visc}.
The radial realization in Appendix~\ref{seriesI:fredholm}, after dilation to radius $B$, makes this construction on the dual of the Dirichlet energy space explicit. In that realization both the potential times $w$ and the curvature times $\phi$ are compact perturbations. By the estimate for zero sources and the Fredholm alternative,
we obtain the existence for both auxiliary inverses. For rough data, take smooth fluxes supported away from the endpoints and approximate $f$ in $G_1$ with zero wall trace. An axis cutoff with derivative bounded by $C/\ScaledRadius$ is admissible since $k\ge1/\ScaledRadius$. At fixed parameters $\kappa$ is bounded, so the sources converge in the energy dual. The inverses converge in the graph of Appendix~\ref{seriesI:fredholm}, while \eqref{engin:ordinary} on differences gives convergence in the weighted norms. In particular this argument requires no trace of $j_1$.
\end{proof}
\subsection{A flux measured by a one-sided Fourier multiplier}
Let $p=(n^2+L^2)^{1/2}$ and $t_0=\nu/L$. With $r=R\ScaledRadius$, we define
\[
 \rho=\min\{1,(p/t_0)^{1/4}(1-r+\sqrt{t_0p})\},\qquad
 m(\eta)=\frac K{\sqrt{K^2+\min\{d^{-1},(\tau\eta)_+\}^2}} .
\]
Here $M=m(D_y)$ acts after the extension by zero in $y=\ScaledRadius^2-1$. Let
$\theta$ be a smooth cutoff equal to one near $\ScaledRadius=1$ and supported where $|y|<c$, with $c=c(c_0)$
small enough to leave a fixed gap to the wall. For a flux pair $q=(j_1,j_2/k)$, let
\[
 \mathcal B(q)=\|\rho(1-\theta)q\|_s+\|M(\theta q)\|_{L^2(dy)}.
\]
\begin{proposition}[Auxiliary estimate in the mixed flux norm]\label{rw07:mixed}
For the auxiliary solution of $P\phi=j_1'+j_2$, there is a decomposition
$\phi=g+h$ with $h$ supported in a fixed enlargement of the critical annulus, still
separated from the axis and the wall, such that
\begin{equation}
 \sqrt{tK}\,e(g)+dK\|h\|_*+t\|kw\|_s
 +t\|\rho(1-\theta)w'\|_s+t\|M(\theta w')\|_{L^2(dy)}
 \lesssim\mathcal B(q).\label{engin:mixed}
\end{equation}
Here $w'=\partial_{\ScaledRadius}w$, including in the Fourier norm.
\end{proposition}

For the change of variables in Section~\ref{eic:section}, let
$\Phi(r)=\phi(r/R)$, $W=T_r\Phi$, $k_r=R^{-1}k(r/R)$ and $Q=(F_1,F_2/k_r)$. For the physical source $F_1'+F_2$ the scaled flux and observations are
\begin{align*}
 j_1&=F_1(R\ScaledRadius)/(LR),& j_2&=F_2(R\ScaledRadius)/L,&
 q&=Q(R\ScaledRadius)/(LR),\\
 W(R\ScaledRadius)&=R^{-2}w,&
 W'(R\ScaledRadius)&=R^{-3}w',&
 k_r(R\ScaledRadius)W(R\ScaledRadius)&=R^{-3}kw .
\end{align*}
Indeed $(\mathcal P\Phi)(R\ScaledRadius)=L (P\phi)(\ScaledRadius)$ for the physical operator of that section. Writing $\mathcal B_r$ for the same mixed norm in $r$, with the critical term $R^{1-s}\|M(\theta\,\cdot)\|_{L^2(dy)}$, gives
\[
 \mathcal B_r(Q)=LR^{2-s}\mathcal B(q),\qquad
 \nu\mathcal B_r(W')=LR^{2-s}t\mathcal B(w').
\]
The coefficients of $\|D_{k_r}g(r/R)\|_{*,r}$ and $\|h(r/R)\|_{*,r}$ after multiplication of \eqref{engin:mixed} by $LR^{2-s}$ are $R^{-s}\sqrt{\nu LK}$ and $LR^{1-s}dK$, respectively.

\begin{lemma}[Viscous difference at the axis]\label{rw07:bridge}
Suppose that $0\le s<1$, $n\ge1$ and $T\phi=w$, where $\phi(B)=0$ and $\phi$ is regular at the
axis. Then
\begin{equation}
 E=(\mathcal H-T)\phi=-2\alpha\phi'/\ScaledRadius+2n\phi/\ScaledRadius^2,
 \qquad \|D_{k,\ScaledRadius} E\|_s\le C_s\|w/\ScaledRadius\|_s .\label{engin:bridge}
\end{equation}
\end{lemma}
\begin{proof}
\emph{Step 1. The first-order equation.} Differentiating $E$, we get
\[
 E'+[(n+2)/\ScaledRadius+J^2\ScaledRadius/n]E=-2\alpha w/\ScaledRadius+2J^2\phi/\ScaledRadius.
\]
With $A=(n+2)/\ScaledRadius+J^2\ScaledRadius/n$ and $\omega=\ScaledRadius^{1-2s}$, we have
\begin{align*}
 \|E'+AE\|_s^2
 &=\|E'\|_s^2+[A\omega|E|^2]_0^B+
   \int_0^B\big(A^2-A'-(1-2s)A/\ScaledRadius\big)|E|^2\omega\,d\ScaledRadius,\\
 A^2-A'-(1-2s)A/\ScaledRadius
 &=\frac{(n+2)(n+2+2s)}{\ScaledRadius^2}
   +\frac{2(n+1+s)}n J^2+\frac{J^4\ScaledRadius^2}{n^2}\ge k^2 .
\end{align*}
At the axis, $E=O(\ScaledRadius^n)$ for smooth regular data. It remains to bound $J^2\|\phi/\ScaledRadius\|_s$.

\emph{Step 2. The bound for $\phi/\ScaledRadius$.} Let $a=\phi/\ScaledRadius$ and
$\vartheta=1-\alpha$. Then $a(B)=0$ and
\[
 -a''-(3-2\vartheta)a'/\ScaledRadius+
 [J^2+(n^2-1+2\vartheta)/\ScaledRadius^2]a=-w/\ScaledRadius.
\]
If $n\ge2$, integrating by parts in $\ScaledRadius^{1-2s}d\ScaledRadius$, we get the terms
$\|a'\|_s^2+J^2\|a\|_s^2$ and the coefficient
$n^2-1-2s-2s^2+2s\vartheta+2\vartheta^2$ of $|a/\ScaledRadius|^2$. By Hardy's inequality, the coefficient after using $\|a'\|_s^2$ is at least $n^2-(1+s)^2>0$,
so that $J^2\|a\|_s\le\|w/\ScaledRadius\|_s$. For $n=1$ the claim is immediate if $J=0$. Otherwise let $z=J\ScaledRadius$. By the maximum
principle, the Green function
of the resulting positive operator with respect to $dv$ is at most the
kernel on the half-line, and we claim that
\[
 C\frac{v^3}{1+v^2}I_1'(\min(z,v))[-K_1'(\max(z,v))]
 \le C\min(v,1)e^{-c|z-v|} .
\]
Indeed, let $f=I_1'$ and $g=-K_1'$. Differentiating
$h''+h'/z-(1+z^{-2})h=0$, we see that $f$ and $g$ solve the homogeneous equation
for $a$. By the Wronskian $I_1K_1'-I_1'K_1=-1/z$, we have
\[
 f g'-f'g=-(1+z^{-2})/z.
\]
Therefore, the Green kernel with the source measure $dv$ is
$f(\min(z,v))g(\max(z,v))v^3/(1+v^2)$. To bound it, we use
\[
 f(z)=\pi^{-1}\int_0^\pi e^{z\cos\theta}\cos^2\theta\,d\theta,\qquad
 g(z)=\int_0^\infty e^{-z\cosh u}\cosh^2 u\,du .
\]
For $0<z\le1$, we have $f(z)\lesssim1$, and $g(z)\lesssim z^{-2}$ by
$\cosh u\asymp e^u$ for $u\ge1$. For $z\ge1$, by
$1-\cos\theta\gtrsim\theta^2$ and $\cosh u-1\ge u^2/2$, we have
$f(z)\lesssim e^z/\sqrt z$ and $g(z)\lesssim e^{-z}/\sqrt z$.
Therefore, the kernel is at most
$C\sqrt{v/z}\,e^{-|z-v|}\lesssim e^{-|z-v|/2}$ if $z,v\ge1$, and at most $Cv^3/\max(z,v)^2\le Cv$ if $z,v\le1$. If one argument is less than $1$ and the other is greater than $1$, the same bounds
give the claim.

\emph{Step 3. Boundedness of the kernel.} After conjugation by $z^{1/2-s}$, the squared integral of the kernel on
$(0,2)^2$ is bounded by
\[
 C\left(\int_0^2z^{1-2s}\,dz\right)
   \left(\int_0^2v^{1+2s}\,dv\right)<\infty .
\]
On $z,v\ge1$, we have $(z/v)^{1/2-s}\le(1+|z-v|)^{|1/2-s|}$, so that the
conjugated kernel has bounded row and column integrals. In the two remaining ranges, one variable is near zero and the other is large, and
the integrable powers at zero are multiplied by an exponential decay
at infinity. By rescaling, we obtain $J^2\|a\|_s\lesssim\|w/\ScaledRadius\|_s$ for $n=1$.
\end{proof}

\begin{lemma}[Energy of the physical wall lift]\label{detail:collar-energy}
Fix a collar $I=(1-c,1)$ with $r^2-\Re\lambda\ge c_0/2$. In the original variables,
let $S=L+\nu p^2$, $H=(\nu/S)^{1/2}$, $m_b=\rho(1)$ and
$k_r=(n^2/r^2+L^2)^{1/2}$. On $I$, let $w_b$ solve
\[
 -\nu T_r w_b+Vw_b=F_1'+F_2,\qquad
 V=il(\lambda-r^2),\qquad w_b|_{\partial I}=0 .
\]
Let $Q_b=\|\rho(F_1,F_2/k_r)\|_{s,I}$. Then
\begin{equation}\label{detail:collar-lift}
 \nu\|\rho w_b'\|_2+\sqrt{\nu S}\|\rho w_b\|_2+
     \nu p\|w_b\|_2\lesssim Q_b .
\end{equation}
Here $T_r$ denotes $T$ in the original radial variable, and the unweighted
norms in this lemma are taken with $dr$ on $I$.
\end{lemma}
\begin{proof}
Let $t_0=\nu/L$, $b_1=(p/t_0)^{1/4}$ and
$\sigma=\min(1,m_b+b_1(1-r)/C_0)$ with a constant $C_0\ge1$. Then $\sigma\asymp_{C_0}\rho$.
If $m_b<1$, then $m_b/b_1=\sqrt{t_0p}\ge H$, and
if $m_b=1$, then $\sigma'=0$. Therefore, $H|\sigma'|\le\sigma/C_0$.

For $\mu=p^2r/(n^2+L^2r^2)$, we have
$T_r w=\mu^{-1}(\mu w')'-k_r^2 w$, and
on $I$, $\mu\asymp1$, $|\mu'/\mu|\lesssim1$ and $k_r\asymp p$.
Let $\gamma=e^{i\tau\pi/4}$. By the sign of the potential, we have
\[
 \Re(\gamma V)
 =\{L(r^2-\Re\lambda)-l\Im\lambda\}/\sqrt2\gtrsim L
\]
if $\epsilon$ is small relative to $c_0$. Taking the inner product with $\sigma^2w_b$ in $L^2(\mu\,dr)$, we use
\begin{align*}
 \int_I(-T_rw_b)\sigma^2\overline w_b\,\mu\,dr
 &=\int_I\sigma^2(|w_b'|^2+k_r^2|w_b|^2)\mu\,dr
   +2\int_I\sigma\sigma' w_b'\overline w_b\,\mu\,dr,\\
 \int_I (F_1'+F_2)\sigma^2\overline w_b\,\mu\,dr
 &=-\int_I F_1(\sigma^2\overline w_b\mu)'dr
   +\int_I F_2\sigma^2\overline w_b\mu\,dr .
\end{align*}
Let $Q_1=\|\sigma w_b'\|_2$ and $Z=\|\sigma w_b\|_2$. Multiplying by $\gamma$,
taking real parts and using $1\le p\le H^{-1}$, we obtain
\[
 \nu(Q_1^2+H^{-2}Z^2)
 \lesssim C_0^{-1}\nu Q_1H^{-1}Z+Q_b(Q_1+H^{-1}Z).
\]
Taking $C_0$ large enough, we obtain the bounds for $Q_1$ and $Z$. This coercivity also gives the
existence of $w_b$ on the collar.
Finally, by $pH\le\min(1,p\sqrt{t_0})\lesssim m_b$, we have
$\nu p\|w_b\|_2\le(pH/m_b)\sqrt{\nu S}\|\rho w_b\|_2\lesssim Q_b$.
\end{proof}

\begin{lemma}[Ordinary flux with a wall weight]\label{rw07:collar}
Under the assumptions of Proposition~\ref{rw07:ordinary}, the solution of
$P\phi=j_1'+j_2$ satisfies
\[
 \sqrt{tK}\,e(\phi)+t\|kw\|_s+t\|\rho w'\|_s
 \lesssim \|\rho(j_1,j_2/k)\|_s .
\]
\end{lemma}
\begin{proof}
\emph{Step 1. The lift near the wall.} We split the two flux components in the original variables with a fixed wall cutoff before
taking the derivative. Let $F_1,F_2$ be the components supported near $r=1$, and let
$w_b$ be given by Lemma~\ref{detail:collar-energy}. Let $\zeta$ be a cutoff with $\zeta=1$ on
their supports and $\zeta=0$ near the inner end of $I$. On the support of
$\zeta'$, we have $\rho\gtrsim_{c_0}1$. We write $T_r=\partial_r^2+b_r\partial_r-k_r^2$.
The function $w_c=\zeta w_b$, extended by zero, satisfies
\begin{align*}
 (-\nu T_r+V)w_c-(F_1'+F_2)
 &=(-2\nu\zeta' w_b)'+\nu(\zeta''-b_r\zeta')w_b .
\end{align*}
By \eqref{detail:collar-lift} and $p\ge1$, the norm of the flux pair on the right-hand side is $O(\nu\|w_b\|_{2,I})\lesssim Q_b$.

\emph{Step 2. The potential of the lift.} Let $T_r\phi_b=w_c$, where $\phi_b$ is regular at the axis and vanishes at the wall.
By the elliptic coercivity, $\|D_r\phi_b\|_*$ is bounded by the supremum
of $|\int_I w_c\bar v\,r\,dr|$ over all $v$ with $v(1)=0$ and
$\|D_rv\|_*=1$. If $\nu p^2\ge L$, then $S\asymp\nu p^2$ and
\[
 \left|\int_I w_c\bar v\,r\,dr\right|
 \lesssim p^{-1}\|w_b\|_2
 \lesssim \frac{Q_b}{p m_b\sqrt{\nu S}}\lesssim\frac{Q_b}{Sm_b}.
\]
If $\nu p^2<L$, let $\bar g=r\zeta\bar v/V$. Since $|V|\gtrsim L$ and
$|V'|\lesssim L$, we have $\|g'\|_2+p\|g\|_2\lesssim L^{-1}$.
Both endpoint values of $g$ vanish, and
\begin{align*}
 \int_I w_c\bar v\,r\,dr
 &=\int_I(F_1'+F_2+\nu T_rw_b)\bar g\,dr\\
 &=-\int_I(F_1+\nu w_b')\bar g'\,dr
    +\int_I(F_2+\nu b_r w_b'-\nu k_r^2w_b)\bar g\,dr .
\end{align*}
By~\eqref{detail:collar-lift}, the last expression is bounded by
$C Q_b/(Lm_b)\lesssim Q_b/(Sm_b)$.

\emph{Step 3. Conclusion.} In the original variables, the coefficient of the elliptic energy is
$A=LR^{2-s}\sqrt{tK}=R^{-s}\sqrt{\nu LK}$, and the coefficient of the two terms with derivatives of $w$ is $\nu$. By
$R\ge t_0^{1/4}$ and $K\le p$, we have
\[
 \frac{A}{Sm_b}\lesssim
 \frac{t_0^{1/2-s/4}\sqrt p}{(1+t_0p^2)\min(1,(t_0p^3)^{1/4})}
 \lesssim
 \begin{cases}
 t_0^{(1-s)/4}p^{-1/4},&t_0p^3\le1,\\
 t_0^{(1-s)/4},&t_0p^3>1 .
 \end{cases},
\]
where the second bound uses $\sqrt p/(1+t_0p^2)\lesssim t_0^{-1/4}$.
This gives the bound for $A\|D_r\phi_b\|_*$. For the remaining terms of fourth
order, let $E=(\mathcal H_r-T_r)\phi_b$. By \eqref{engin:bridge}, we have
\[
 \nu T_r E=(\nu E')'+\nu(b_rE'-k_r^2E),\qquad
 \nu\|D_rE\|_s\lesssim\nu\|k_rw_c\|_s\lesssim Q_b.
\]
In the rescaled variables, the other residual is $4i\tau\alpha\phi_b$. It
vanishes at the wall and satisfies $G_1(\alpha\phi_b)\lesssim e(\phi_b)$. Therefore, the
smooth-source term on the right-hand side of \eqref{engin:ordinary}, multiplied by $LR^{2-s}$,
is at most $C A\|D_r\phi_b\|_*$. We also apply \eqref{engin:ordinary} to the
ordinary divergence residual and to the flux away from the wall, where
$\rho\gtrsim_{c_0}1$. Adding the lift, we complete the proof.
\end{proof}

\begin{lemma}[Critical flux and elliptic decomposition]\label{rw07:critical}
Let $dK$ be sufficiently small, and split $q$ by the fixed cutoff $\theta$
in Proposition~\ref{rw07:mixed}. For the scalar second-order equation
$(-tT+i\tau(1-\ScaledRadius^2+ib))w=\partial_{\ScaledRadius}(\theta j_1)+\theta j_2$,
there is a compactly supported annular approximate solution $w_c$ with
ordinary divergence residual at most $C\mathcal B(q)$. Its Dirichlet
inverse $T\phi_c=w_c$ has a decomposition $\phi_c=g_c+h$ with $h$ supported
in an enlarged annulus and
\begin{align*}
 &\sqrt{tK}\,e(g_c)+dK\|h\|_*+t\|kw_c\|_s\\
 &\qquad+t\|(1-\theta)w_c'\|_s+t\|M(\theta w_c')\|_2
 \lesssim \mathcal B(q).
\end{align*}
\end{lemma}
\begin{proof}
\emph{Step 1. The equation with frozen coefficients.} In a patch of the critical annulus, let $y=\ScaledRadius^2-1$ and $\beta=dK$, and write the
source as $\partial_y h_1+h_0$. Since $\partial_{\ScaledRadius}=2\ScaledRadius\partial_y$ and $\partial_y(2\ScaledRadius)=1/\ScaledRadius$, we have
\[
 h_1=2\ScaledRadius\theta j_1,\qquad h_0=\theta j_2-\ScaledRadius^{-1}\theta j_1,\qquad
 \partial_y h_1+h_0=\partial_{\ScaledRadius}(\theta j_1)+\theta j_2 .
\]
On the annulus, $\ScaledRadius\asymp1$ and $k\asymp K$, and the normalized coefficients $\ScaledRadius$, $\ScaledRadius^{-1}$ and $k/K$ are smooth Fourier multipliers after localization. Therefore,
\[
 \|Mh_1\|_2+K^{-1}\|Mh_0\|_2\lesssim\mathcal B(q).
\]
For a frozen principal coefficient $a>0$, the Fourier kernel of the resolvent is an integral
over $z\le v$ in $v=d\tau\eta$ and satisfies
\[
 |\mathcal K(v,z)|\le C\exp[-c(v-z)(1+v^2+z^2)].
\]
Indeed, $\int_z^v u^2du$ is at least $(v-z)(v^2+z^2)/6$ and at least $(v-z)^3/12$, and
the real spectral shift adds at most $|b|(v-z)/d$ to the exponent. The change of the frequency variable gives a factor $d^{-1}$
for $h_0$ and $d^{-2}z$ for $h_1$. Since $m(\tau v/d)\le m(\tau z/d)$ for $z\le v$, by Schur's test, we get
\begin{equation}
 t\|MU_y\|+d^2\|MU\|+tK\|U\|\lesssim\|Mh_1\|+d\|Mh_0\| .\label{engin:volterra}
\end{equation}
For the unweighted term, we used $m\gtrsim dK$. Let $\langle\eta\rangle_K^2=K^2+\eta^2$. We also claim that
\[
 \left\|\min\left(\frac{\sqrt{tK}}{\langle\eta\rangle_K},\frac{dK}{\langle\eta\rangle_K^2}\right)\widehat U\right\|_2
 \lesssim \|Mh_1\|+K^{-1}\|Mh_0\|.
\]
Divided by $d^2$, this weight is
$P_\beta(v)=\min(\sqrt\beta/(\beta^2+v^2)^{1/2},\beta/(\beta^2+v^2))$, so that
it suffices to bound the operator with the kernel $P_\beta(v)(|z|+\beta)\mathcal K(v,z)/m(\tau z/d)$.
For $z<0$, we have $m(\tau z/d)=1$. By $u=v-z$, $|z|^2\le2v^2+2u^2$ and $0<\beta\le1$, we get
\begin{align*}
 \int_{-\infty}^{\min(v,0)}(|z|+\beta)^2|\mathcal K(v,z)|^2\,dz
 &\lesssim\int_0^\infty(1+v^2+u^2)e^{-cu(1+v^2)}\,du\lesssim1,\\
 \int_{\mathbb R} P_\beta(v)^2\,dv
 &\le\int_{\mathbb R}\frac{\beta}{\beta^2+v^2}\,dv=\pi .
\end{align*}
Therefore, the kernel on $z<0$ has a uniformly bounded Hilbert--Schmidt norm.
For $0\le z\le v\le1$, we have $m(\tau z/d)=\beta/(\beta^2+z^2)^{1/2}$, and therefore
\[
 P_\beta(v)\frac{z+\beta}{m(\tau z/d)}
 \le \frac{(\beta+v)^2}{\beta^2+v^2}\le2 .
\]
For $v\ge1$ and $0\le z\le v$, we use $P_\beta(v)\le\beta/v^2$, $m(\tau z/d)\gtrsim\beta$ and $z+\beta\le2v$. Thus, for $z\ge0$, the full kernel is bounded by $C e^{-c(v-z)}\mathbf1_{z\le v}$. Its row and column integrals are at most $C/c$, and by Schur's test, we obtain the claim.

\emph{Step 2. Variable coefficients.} On each fixed annular patch, the scalar operator is
$-t a(y)\partial_y^2+t b_1(y)\partial_y+t b_0(y)-i\tau y-\tau b$, where
$a=4(1+y)$ and the fixed derivatives of $b_1$ and $b_0/K^2$ are bounded. We have
$\|(MA-AM)\partial_y U\|\le C_A\|MU\|$ by convolution and
$|\eta|\,|m(\eta+h)/m(\eta)-1|\lesssim |h|(1+|h|/K)$.
Here, for $|h|<|\eta|/2$, we use $|(\log m)'|\lesssim1/|\eta|$ on comparable nonzero
frequencies, and otherwise we use the Lipschitz bound for the capped frequency.
We extend the coefficients from a patch of width $\ell$ to the line, keeping
$\|a-a_*\|_\infty\le C\ell$, and write $(a-a_*)U''=((a-a_*)U')'-a'U'$.
The contribution of this difference to the right-hand side of \eqref{engin:volterra} is at most
$C\ell t\|MU'\|+C_\ell t\|MU\|+C_\ell dt\|MU'\|$, and
the error in the coefficient of order zero contributes at most $C_\ell dtK^2\|MU\|$. For
$N(U)=t\|MU'\|+d^2\|MU\|$ the total error in the flux norm of \eqref{engin:volterra} is at most
$[C\ell+C_\ell(d+\beta^2)]N(U)$, since $dtK^2/d^2=\beta^2$. Taking first $\ell$ small and then $\beta$ small, the frozen inverse composed with this error is a contraction in $N$. For fixed parameters $N$ is equivalent to the $H^1$ norm, so the Neumann series gives the extended solution. In the second estimate the factor $K^{-1}$ in place of $d$ costs at most $C_\ell t(K^{-1}\|MU'\|+K\|MU\|)\lesssim_\ell N(U)$, since $tK/d^2=\beta$.

\emph{Step 3. Localization.} We first partition the flux and then take its divergence, and we solve each equation with variable coefficients on the whole line before multiplying by a cutoff $\zeta$. The cutoff gives the additional source
$(-2ta\zeta'U)'+t(a\zeta''+2a'\zeta'+b_1\zeta')U$, whose unweighted flux norm is bounded by $tK\|U\|$. The multiplication by $\zeta$ preserves the second estimate,
since $P_\beta(d\eta)/P_\beta(d\xi)\lesssim(1+|\eta-\xi|/K)^2$.
Thus, we obtain a compactly supported $w_c(\ScaledRadius)$ which satisfies the scalar second-order equation
up to an ordinary divergence source of size $C\mathcal B(q)$.

To estimate $(1-\theta)w_c'$ away from the critical circle, we apply the unweighted second-order
estimate to $(1-\theta)w_c$, where the cutoff gives a source of the same divergence form.
The additional source $\theta'\theta j_1$ is controlled in $H^{-1}_K$, since
$m(\eta)\gtrsim K/\langle\eta\rangle_K$. Indeed, for such a source $a$, let
$v=(K^2-\partial_y^2)^{-1}a$, so that $a=(-v')'+K^2v$ with unweighted flux norm at most $CK^{-1}\|Ma\|$. Multiplying by a fixed cutoff equal to one on the support of the source, we only add
terms of the same size. The other fluxes have the factor $(1-\theta)\theta$.
The ordinary second-order estimate used here follows as in \eqref{engin:weakmass}
with $u=w$. In the weighted real part of $-T$, after using the Hardy inequality with the constant $s^2$, the coefficient of $|w/\ScaledRadius|^2$ is
$n^2+2s-s^2-2(1+s)\alpha+2\alpha^2\ge n^2-1+(1-s)(1+3s)/2$, so that
the weighted real part is at least a positive multiple of $\|D_{k,\ScaledRadius} w\|_s^2$. More precisely, retain $\delta\|w'\|_s^2$ before applying Hardy's inequality. The lower bound then decreases by $\delta s^2$, which is absorbed for $\delta>0$ sufficiently small depending only on $s<1$.

\emph{Step 4. The decomposition of $\phi_c$.} We solve
$(\partial_y^2-K^2)v=w_c$ on the line and decompose $v=v_1+v_2$ by choosing the smaller weight at each frequency. Then
\[
\sqrt{tK}\|v_1\|_{H^1_K}+dK\|v_2\|_2\lesssim\mathcal B(q) .
\]
Let $T\phi_c=w_c$ with the auxiliary Dirichlet condition, and let
$h=\zeta v_2/[4(1+y)]$ and $g=\phi_c-h$, where $\zeta=1$ on the support of $w_c$
and $\zeta$ is compactly supported in the enlarged annulus. Let $A=4(1+y)$ and $b_2=\zeta/A$, so that
$T=A\partial_y^2+4\alpha\partial_y-k^2$.
Since $\zeta w_c=w_c$, we have
\begin{align*}
 w_c-Th
 &=\zeta(v_1''-K^2v_1)
    -(2Ab_2'+4\alpha b_2)v_2'\\
 &\quad -(Ab_2''+4\alpha b_2'-k^2b_2+K^2\zeta)v_2 .
\end{align*}
Since the coefficient of $v_2'$ and its derivative are bounded,
$c v_2'=(cv_2)'-c'v_2$ has $H^{-1}_K$ norm at most $C\|v_2\|_2$.
The last coefficient is $O(K^2)$, and $\|F\|_{H^{-1}_K}\le K^{-1}\|F\|_2$.
The $v_1$ term has $H^{-1}_K$ norm at most $C\|v_1\|_{H^1_K}$.
By the elliptic duality and $\sqrt{tK}K/(dK)=\sqrt{dK}$, we obtain
\[
 \sqrt{tK}\,e(\phi_c-h)+dK\|h\|_*
 \lesssim \sqrt{tK}\|v_1\|_{H^1_K}
           +(1+\sqrt{dK})dK\|v_2\|_2
 \lesssim \mathcal B(q).
\]
\end{proof}

\begin{lemma}[Annular source with only an $L^2$ bound]\label{rw07:annular}
Suppose that $dK\le1$ and that $H$ is supported in the fixed critical annulus.
Let $(-tT+i\tau(1-\ScaledRadius^2+ib))w_a=H$ and $T\phi_a=w_a$, with homogeneous
Dirichlet data for both functions. Then
\begin{equation}
 \sqrt{tK}\,e(\phi_a)+t\|D_{k,\ScaledRadius} w_a\|_s\lesssim d\|H\|_s .\label{engin:annulus}
\end{equation}
\end{lemma}
\begin{proof}
\emph{Step 1. The bounds for $w_a$.} We use the second-order version of \eqref{engin:weakmass}, obtained by taking
$u=w$ in its proof, with $j_1=j_2=0$ and $g=H$. Let $G=\|H\|_s$. Then
$\|w_a\|_s\lesssim d^{-1}G$ and $t\|D_{k,\ScaledRadius} w_a\|_s\lesssim dG$.
Since $H$ is supported in an annulus, we have $\|H\|_*\lesssim G$,
and the same two bounds hold in the ordinary measure.

\emph{Step 2. The part near the critical circle.} Let $v(B)=0$ and
$\|D_{k,\ScaledRadius} v\|_*=1$, and let $\CriticalCoordinate=1-\ScaledRadius^2$. On a fixed annulus about $\ScaledRadius=1$,
by the one-dimensional interpolation, we have $\|v\|_{\infty}\lesssim K^{-1/2}$.
Let $\chi=\chi_0(\CriticalCoordinate/d)$, where $\chi_0$ is smooth and real, $\chi_0=0$ on
$[-1,1]$ and $\chi_0=1$ outside $(-2,2)$, so that
$|\partial_{\CriticalCoordinate}\chi|\lesssim d^{-1}$ on $d<|\CriticalCoordinate|<2d$.
Since $\ScaledRadius\,d\ScaledRadius=|d\CriticalCoordinate|/2$, we have
\[
 |(w_a,(1-\chi)v)_*|
 \le\|w_a\|_*\|(1-\chi)v\|_*
 \lesssim (G/d)\sqrt{d/K}.
\]
If $d$ is bounded below, the last bound for $(1-\chi)v$ also
follows from $K\le d^{-1}$ and $k\ge1/\ScaledRadius$ on the bounded support of $1-\chi$.

\emph{Step 3. The complementary part.} Let $z=\chi v/\overline{i\tau(\CriticalCoordinate+ib)}$ on $|\CriticalCoordinate|>d$ and $z=0$ on $|\CriticalCoordinate|\le d$.
On the critical annulus, we have
\[
 \int_{|\CriticalCoordinate|>d}|\CriticalCoordinate|^{-2}\,|d\CriticalCoordinate|\lesssim d^{-1},\qquad
 \int_{|\CriticalCoordinate|>d}|\CriticalCoordinate|^{-4}\,|d\CriticalCoordinate|\lesssim d^{-3}.
\]
By the first integral, $\|z\|_{*,\operatorname{supp}H}\lesssim(dK)^{-1/2}$. In $D_{k,\ScaledRadius} z$, the terms with $D_{k,\ScaledRadius} v$ have norm at most $C/d$, and
the terms with derivatives of the cutoff and of the reciprocal contribute at most
$CK^{-1/2}d^{-3/2}$. Outside a fixed critical annulus, we use
$|\CriticalCoordinate|\gtrsim1+\ScaledRadius^2$ and $k\ge1/\ScaledRadius$. Integrating
by parts in the equation, we get
\begin{align*}
 |(w_a,\chi v)_*|
 &\le |(H,z)_*|+t|(Tw_a,z)_*|\\
 &\lesssim G(dK)^{-1/2}
        +t\|D_{k,\ScaledRadius} w_a\|_*\big(d^{-1}+K^{-1/2}d^{-3/2}\big)
 \lesssim G(dK)^{-1/2}.
\end{align*}
Here the last step uses $t\|D_{k,\ScaledRadius} w_a\|_*\lesssim dG$ and $dK\le1$.
Taking $v=\phi_a/e(\phi_a)$ in the elliptic energy estimate, we obtain
$e(\phi_a)\lesssim (dK)^{-1/2}G$. Since $t=d^3$, this proves
\eqref{engin:annulus}.
\end{proof}

\begin{proof}[Proof of Proposition~\ref{rw07:mixed}]
If $dK$ is bounded below, $M$ is comparable to the identity, and we apply
Lemma~\ref{rw07:collar} with $h=0$. Otherwise, we apply Lemma~\ref{rw07:collar} to the
flux with $1-\theta$ and Lemma~\ref{rw07:critical} to the flux with $\theta$, and
write $\phi_c=g_c+h$. We correct $h$ by the solution $\phi_a$ of
Lemma~\ref{rw07:annular} with $H=-4i\tau\alpha h$, whose contribution is bounded by
\[
 d\|H\|_s\lesssim d(n^2/K^2)\|h\|_*\le dK\|h\|_*.
\]
Let $E=(\mathcal H-T)(\phi_c+\phi_a)$ and $b_1=(2\alpha-1)/\ScaledRadius$. We apply Proposition~\ref{rw07:ordinary} to the ordinary residual of the patches, the
divergence source $tTE$ and the smooth source
$-4i\tau\alpha(g_c+\phi_a)$. We have
\begin{align*}
 tTE&=(tE')'+t(b_1E'-k^2E),\\
 \|(tE',t(b_1E'-k^2E)/k)\|_s
 &\lesssim t\|D_{k,\ScaledRadius} E\|_s\lesssim t\|k(w_c+w_a)\|_s,\\
 G_1(\alpha(g_c+\phi_a))
 &\lesssim e(g_c)+e(\phi_a),
\end{align*}
where we used $|b_1|+|\alpha'|\lesssim k$, $\kappa\ge1$ and
Lemma~\ref{rw07:bridge}. Including $\phi_a$ and the last correction in
$g$, we obtain \eqref{engin:mixed}.
\end{proof}

\paragraph{Necessity of the critical multiplier.}
The fourth-order equation shows why the derivative of $w$ in \eqref{engin:mixed} is localized before applying $M$. We fix $R,n,L$, take $b=0$, and let $t\downarrow0$. For a nonzero $a\in C_c^\infty(\{\ScaledRadius:\theta(\ScaledRadius)=1\}^{\circ})$ with support separated from the axis and the wall, we define
\[
 \phi_t=t^5 a(\ScaledRadius)e^{i\tau \ScaledRadius^2/t^2},\qquad
 w_t=T\phi_t,\qquad u_t=\mathcal H\phi_t,\qquad b_1=(2\alpha-1)/\ScaledRadius .
\]
Both auxiliary wall conditions hold. In the fourth-order equation in the scaled variable, we choose the fluxes
\begin{align*}
 j_{1,t}&=-t(u_t'+b_1u_t),\\
 j_{2,t}&=t(b_1'+k^2)u_t+i\tau(1-\ScaledRadius^2)w_t+4i\tau\alpha\phi_t .
\end{align*}
Since $T=\partial_{\ScaledRadius}^2+b_1\partial_{\ScaledRadius}-k^2$, we have $j_{1,t}'+j_{2,t}=P\phi_t$.
On the support of $a$, we have $k\asymp1$ for these fixed parameters, and
\[
 w_t,u_t=O(t),\qquad
 t w_t'=e^{i\tau \ScaledRadius^2/t^2}\big[-8i\tau \ScaledRadius^3a(\ScaledRadius)+O(t^2)\big].
\]
Since $1-R\ScaledRadius$ is bounded below on this fixed support, $\rho=1$ there for small $t$. Thus, $\liminf_{t\downarrow0}t\|\rho w_t'\|_s>0$, while
$\|j_{2,t}/k\|_s\lesssim t$.

In $y=\ScaledRadius^2-1$, the first flux equals $e^{i\tau y/t^2}A_t(y)$,
where $A_t$ has a fixed compact support and uniformly bounded derivatives of every fixed order. Let $N=t^{-2}$ and $d=t^{1/3}$.
For $|\eta-\tau N|\le N/2$, the multiplier is $K/(K^2+d^{-2})^{1/2}\lesssim d$.
For the other frequencies, integrating by parts in the Fourier transform of $A_t$, we have
$|\widehat A_t(\eta-\tau N)|\le C_j(1+|\eta-\tau N|)^{-j}$. By Plancherel's theorem, we get
\[
 \|Mj_{1,t}\|_2^2\le C d^2\|A_t\|_2^2+C_j N^{1-2j},\qquad
 \mathcal B\big(j_{1,t},j_{2,t}/k\big)\lesssim d+t\longrightarrow0.
\]
Therefore, the ordinary term $t\|\rho w_t'\|_s$ cannot replace the mixed derivative in Proposition~\ref{rw07:mixed}.
\section[The helical Dirichlet equation]{The helical Dirichlet equation at an interior critical circle}
\label{engspin:III}
The horizontal circular component of angular order $m=n+1$ satisfies
a scalar Dirichlet equation. At the critical radius $R$, the imaginary part of $il(\lambda-r^2)$
vanishes. At distance $|r-R|=b\ll R$, its magnitude is
$L|r^2-R^2|=Lb(r+R)\asymp LRb$, while the radial diffusion of a
function varying on this scale has size $\nu/b^2$.
Balancing the two, we get the width $b=(\nu/(LR))^{1/3}$ of the critical layer.
Fix $0<c_0<1$, and let $L=|l|>0$, $n\ge1$, $m=n+1$, $t_0=\nu/L$,
$R=\sqrt{\Re\lambda}>0$, $k^2=n^2/r^2+L^2$, $\kappa=rk$ and $p=k(1)$.
We suppose that
\[
 \sqrt{t_0}\le R^2\le1-c_0,\qquad
 |l\Im\lambda|\le\epsilon\sqrt{\nu L},\qquad 1/2\le s<1 .
\]
We take $\epsilon>0$ small enough depending on
$s$ and $c_0$. All constants below may depend on $s$, $c_0$ and the cutoffs. Let
$b=(t_0/R)^{1/3}$, $d=b/R$, $K=\kappa(R)$ and
$\Gamma_s=R^{-s}\sqrt{t_0K}$. In the variable $y=r^2/R^2-1$, let $\theta$ be a smooth cutoff
equal to one near zero and supported in a fixed
annulus separated from the axis and from the wall, with both separations
measured in $y$. We define
\begin{align*}
 M(\xi)&=\frac{K}{\sqrt{K^2+\min(d^{-1},(\operatorname{sgn}(l)\xi)_+)^2}},\\
 m_b&=\min(1,(t_0p^3)^{1/4}),\qquad
 \rho=\min(1,m_b+(p/t_0)^{1/4}(1-r)).
\end{align*}
Equivalent wall weights give the same bounds. With the measure $r^{1-2s}dr$
for $\|\cdot\|_s$ and $r\,dr$ for $\|\cdot\|_*$, we set
\[
 \mathcal B(g)=\|\rho(1-\theta)g\|_s+
 R^{1-s}\|M(D_y)[\theta g]\|_{L^2(dy)} .
\]
The localized function is extended by zero in $y$. In the original variable $v=r^2$, with $Q=K/R^2$ and $D=R^2d=(t_0R^2)^{1/3}$, the symbol is
\[
 m_v(\zeta)=\frac{Q}{\sqrt{Q^2+\min(D^{-1},(\operatorname{sgn}(l)\zeta)_+)^2}}
 =M(R^2\zeta).
\]
For $g_v(v)=g_y(v/R^2-1)$, we have
$\widehat{g_v}(\zeta)=R^2 e^{-iR^2\zeta}\widehat{g_y}(R^2\zeta)$ and
$\|m_v\widehat{g_v}\|_2=R\|M\widehat{g_y}\|_2$.
Together with the radial weight on the critical annulus, this gives the factor $R^{1-s}$.

\begin{proposition}[Helical Dirichlet estimate]\label{engspin:prop}
Let $f$ be the regular Dirichlet solution of
\[
 [-\nu\Delta_{m,l}+il(\lambda-r^2)]f=H_1+H_2+H_3,\quad f(1)=0,
 \quad \Delta_{m,l}=\partial_r^2+r^{-1}\partial_r-m^2/r^2-L^2 .
\]
With $D_k=(\partial_r,k)$, we have
\begin{align}
 \nu\big[\|\kappa kD_kf\|_s+\mathcal B(\kappa\Delta_{m,l}f)\big]
 &\le C\big[\mathcal B(\kappa H_1)
 +\Gamma_s\|(\partial_r^2H_2,k\partial_rH_2,k^2H_2)\|_* \notag\\
 &\hspace{25mm}+b\|\kappa D_kH_3\|_s\big].\label{engspin:IIIest}
\end{align}
If $H_1=H_3=0$, we also have
\[
 \nu\bigl(\|\kappa kD_kf\|_s+
       \|\rho(1-\theta)\kappa\Delta_{m,l}f\|_s\bigr)
 \le C\Gamma_s\|kD_kH_2\|_* .
\] These estimates allow arbitrary wall values of the
differentiable sources and impose no trace condition on the rough source.
All bounds hold for $dK$ arbitrarily small or large. In particular,
they apply to both parts of Region III, including the interval where
$R\ge\nu L^2$ but $R^2<\nu L^2$.
\end{proposition}

\subsection{Scaling, energy and the wall weight}
Here $b$ denotes a length. We write $\eta$ for the scaled imaginary part denoted by $b$ in Section~\ref{engin:section}. For $l<0$ conjugate the scalar equation and replace $(l,\lambda)$ by $(-l,\bar\lambda)$. This preserves the mixed norm since $\widehat{\bar g}(\xi)=\overline{\widehat g(-\xi)}$ and $M_{-l}(\xi)=M_l(-\xi)$. We may thus assume $l>0$. Let $\ScaledRadius=r/R$, $S=1/R$, $J=LR$ and $t=t_0/R^4=d^3$.
In the following proof, $k^2=n^2/\ScaledRadius^2+J^2$, $\kappa=\ScaledRadius k$,
$D_{k,\ScaledRadius}=(\partial_{\ScaledRadius},k)$, and the measures use $\ScaledRadius$ in place of $r$.
For a single source, let $u(\ScaledRadius)=f(R\ScaledRadius)$, $h(\ScaledRadius)=H(R\ScaledRadius)/(LR^2)$ and
$\eta=\Im\lambda/R^2$. The scaled equation is
\[
 Pu=-t\Delta_{m,J}u+i(1-\ScaledRadius^2)u-\eta u=h,\qquad
 |\eta|\le\epsilon\sqrt t,\quad u(S)=0 .
\]
Let $Z_o$ be the sum of the gradient and exterior Laplacian norms, let $Z_c$ be the Laplacian norm near the critical circle, and let $B(h)$ be the corresponding norm of the source, that is,
\begin{align*}
 Z_o&=\|\kappa kD_{k,\ScaledRadius} u\|_s+\|\rho(1-\theta)\kappa\Delta_{m,J}u\|_s,
 &Z_c&=\|M(\theta\kappa\Delta_{m,J}u)\|_2,\\
 B(h)&=\|\rho(1-\theta)\kappa h\|_s+\|M(\theta\kappa h)\|_2 .
\end{align*}
Here and below, a norm involving $M$ is taken with $dy$ on the extended line.
For differentiable data, let
\[
 G_1=\|kD_{k,\ScaledRadius} h\|_*,\qquad G_2=G_1+\|h''\|_*,\qquad G_3=\|\kappa D_{k,\ScaledRadius} h\|_s .
\]
Since $R^4\ge t_0$, we have $0<d\le1$ and $t=d^3$.
In these variables, the estimates for rough and differentiable sources are
\begin{equation}\label{engspin:normalized}
 t(Z_o+Z_c)\lesssim B(h),\qquad
 tZ_o\lesssim\sqrt{tK}G_1,\qquad
 t(Z_o+Z_c)\lesssim\min(\sqrt{tK}G_2,dG_3).
\end{equation}
After summing the localized estimates, we multiply by the factor
$LR^{3-s}$ to return to the original variables. We first take smooth sources vanishing near the axis. Then $u=\ScaledRadius^m v$ with $v$ smooth and even there. The density argument at the end of the proof of Proposition~\ref{engspin:prop} removes this restriction.

\begin{lemma}[Energy and the ordinary Dirichlet estimate]
\label{rw08:ordinary}
Let $Pu=h$ with $u(S)=0$, and let $u$ be regular at the axis. For $j=s,s-1$, we have
\[
 d\|u\|_j+d^2\|(u',mu/\ScaledRadius,Ju)\|_j\le C_s\|h\|_j,
\]
and
\begin{equation}\label{engspin:IIIordinary}
 t(\|\Delta_{m,J}u\|_j+\|kD_{k,\ScaledRadius} u\|_j)\lesssim\|h\|_j .
\end{equation}
The constants are uniform in $S\ge(1-c_0)^{-1/2}$, $J$ and $n$.
\end{lemma}

\begin{proof}
\emph{Step 1. The first derivatives.} Let
$N=\|u\|_j$, $D_1=\|(u',mu/\ScaledRadius,Ju)\|_j$, $E=\|h\|_j$ and
$w=\ScaledRadius^{-j}u$. Conjugating the diffusion in $\ScaledRadius\,d\ScaledRadius$, we have
\begin{align*}
 -\ScaledRadius^{-j}\Delta_{m,J}(\ScaledRadius^jw)
 &=-w''-(1+2j)\ScaledRadius^{-1}w'+[(m^2-j^2)\ScaledRadius^{-2}+J^2]w,\\
 \Re(-\Delta_{m,J}u,u)_j
 &=\|w'\|_*^2+(m^2-j^2)\|w/\ScaledRadius\|_*^2+J^2\|w\|_*^2 ,
\end{align*}
where we used $2\Re\int w'\bar w\,d\ScaledRadius=[|w|^2]_0^S=0$. In particular, we have
$\|u'\|_j^2=\|w'\|_*^2+j^2\|w/\ScaledRadius\|_*^2$. By $m\ge2$ and $|j|<1$,
we get $D_1^2\lesssim\Re(-\Delta_{m,J}u,u)_j$, and taking the real part of the equation, we obtain
\[
tD_1^2\lesssim EN+|\eta|N^2 .
\]
Let $q$ be a smooth real function with the same sign as $1-\ScaledRadius^2$, $|q|\le1$, $|q'|\lesssim d^{-1}$ and $q=\operatorname{sgn}(1-\ScaledRadius^2)$ outside $I_d=\{|\ScaledRadius-1|<cd\}$, where $c=c(c_0)$ is such that a fixed enlargement of this interval lies inside the wall. Taking the imaginary part of the inner product of the conjugated equation with $qw$, where the real potential terms and the integral of $q|w'|^2$ vanish, we get
\begin{align*}
 \int_0^S q(1-\ScaledRadius^2)|w|^2\ScaledRadius\,d\ScaledRadius
 &=\Im(\ScaledRadius^{-j}h,qw)_*
   -t\Im\int_0^S(q' \ScaledRadius-2jq)w'\bar w\,d\ScaledRadius\\
 &\le EN+C(t/d)ND_1+CtD_1^2.
\end{align*}
Here we used $\|w'\|_*\lesssim D_1$ for the term with $q'$ and
$\|w/\ScaledRadius\|_*\lesssim D_1$ for the drift term. On a fixed annulus $I$ about $1$, for a cutoff
$\psi\in C_c^\infty(I)$ equal to one on $I_d$, we have
\[
 \|\psi \ScaledRadius^{1/2}w\|_\infty^2
 \le 2\|\psi \ScaledRadius^{1/2}w\|_2\|(\psi \ScaledRadius^{1/2}w)'\|_2
 \lesssim N D_1,\qquad \int_{I_d}|w|^2\ScaledRadius\,d\ScaledRadius\lesssim dND_1 ,
\]
since $k\gtrsim1$ on $I$. Outside $I_d$, we have $q(1-\ScaledRadius^2)\ge c'd$.
Adding the contribution of $I_d$, we obtain
\[
 dN^2\lesssim d^2ND_1+EN+tD_1^2+(t/d)ND_1 .
\]
By $t=d^3$ and Young's inequality, we have $d^2ND_1\le
\alpha dN^2+C_\alpha tD_1^2$. Taking $\alpha$ small and using the
real part, we get
\[
 dN^2\le C(EN+|\eta|N^2).
\]
Taking $\epsilon$ small enough so that $C|\eta|/d\le C\epsilon\le1/2$,
we get $dN\lesssim E$ and $d^2D_1\lesssim E$.
Taking the imaginary part of the inner product with $w$ itself, we also have
$\|\ScaledRadius u\|_j^2\lesssim N^2+EN+tD_1^2$.
In particular, $t\|\ScaledRadius u\|_jD_1\lesssim E^2$.

\emph{Step 2. The second derivatives.} Let $u=\ScaledRadius^m v$, $B=2m+1$, $a=B-2j$
and $D_a^0=-\partial_{\ScaledRadius}^2-a \ScaledRadius^{-1}\partial_{\ScaledRadius}+J^2$, and let $(\ ,\ )_a$ be the inner product of $L^2(\ScaledRadius^a d\ScaledRadius)$. Taking the inner product of the equation with $D_a^0v$, we get
\[
 t\Re(D_B^0v,D_a^0v)_a
 =\Re(\ScaledRadius^{-m}h,D_a^0v)_a
   -\Re(i(1-\ScaledRadius^2)v,D_a^0v)_a+\eta\Re(v,D_a^0v)_a .
\]
Let $L_c=-\partial_{\ScaledRadius}^2-c\ScaledRadius^{-1}\partial_{\ScaledRadius}$. Since $v(S)=0$ and $v'(0)=0$, we have
\[
 2\Re(v'',v'/\ScaledRadius)_a=S^{a-1}|v'(S)|^2-(a-1)\|v'/\ScaledRadius\|_a^2 .
\]
Therefore,
\begin{align*}
 \Re(L_Bv,L_av)_a
 &=\|v''\|_a^2+(a+B)\Re(v'',v'/\ScaledRadius)_a+aB\|v'/\ScaledRadius\|_a^2\\
 &=\|v''+(a-1)v'/(2\ScaledRadius)\|_a^2
  +\tfrac14(a+1)(2B-a+1)\|v'/\ScaledRadius\|_a^2\\
 &\quad+\tfrac12(B+1)S^{a-1}|v'(S)|^2 .
\end{align*}
By $|a-B|<2$ and $B\ge5$, the second coefficient is comparable to $B^2$.
For $D_c^0=L_c+J^2$, the additional terms are
\begin{align*}
 &J^4\|v\|_a^2+J^2\Re((L_B+L_a)v,v)_a\\
 &\qquad=J^4\|v\|_a^2+
       J^2\{2\|v'\|_a^2+\tfrac12(B-a)(a-1)\|v/\ScaledRadius\|_a^2\}.
\end{align*}
If $B-a=2j<0$, integrating $(\ScaledRadius^{a-1}|v|^2)'$, we get
$(a-1)\|v/\ScaledRadius\|_a\le2\|v'\|_a$, and the sum in the braces is at least
$[2+4j/(a-1)]\|v'\|_a^2\ge\|v'\|_a^2$.
For the transport term, integrating by parts and taking the real part, we get
\[
 |\Re(i(1-\ScaledRadius^2)v,D_a^0v)_a|
   =|\Re(-2i\ScaledRadius v,v')_a|
   \le2\|\ScaledRadius u\|_j\|u'\|_j ,
\]
where we used $\ScaledRadius^m v'=u'-mu/\ScaledRadius$ and that $(\ScaledRadius u,mu/\ScaledRadius)_j$ is real. Thus, for $N_2=\|D_B^0v\|_a+\|D_a^0v\|_a$, we have
\[
 tN_2^2\lesssim (E+|\eta|N)N_2+\|\ScaledRadius u\|_jD_1
 \lesssim EN_2+E^2/t .
\]
This gives $t\|\Delta_{m,J}u\|_j=t\|D_B^0v\|_a\lesssim E$.

\emph{Step 3. The angular terms.} Let $z=\log \ScaledRadius$, $b=1+j$ and $g=\ScaledRadius^{-1-j}u$.
Since $g(\log S)=0$ and $g,g'\to0$ as $z\to-\infty$, we have
\begin{align*}
 \|\Delta_{m,0}u\|_j^2
 &=\|g''+2bg'+(b^2-m^2)g\|_{L^2(dz)}^2\\
 &=\|g''\|_2^2+2(b^2+m^2)\|g'\|_2^2
   +(m^2-b^2)^2\|g\|_2^2+2b|g'(\log S)|^2 .
\end{align*}
Here $0<b\le1+s<2\le m$, so that $m^2-b^2\gtrsim_s m^2$. We also have
\[
 \|\Delta_{m,J}u\|_j^2=
 \|\Delta_{m,0}u\|_j^2+
  2J^2\Re(-\Delta_{m,0}u,u)_j+J^4\|u\|_j^2 .
\]
By the energy identity of Step~1, $J\|(u',mu/\ScaledRadius)\|_j$ is bounded.
Since $u'/\ScaledRadius=\ScaledRadius^{j-1}(g'+bg)$ and $u/\ScaledRadius^2=\ScaledRadius^{j-1}g$, the
logarithmic identity gives the bound for $m\|u'/\ScaledRadius\|_j+m^2\|u/\ScaledRadius^2\|_j$. Combining
these bounds, we obtain \eqref{engspin:IIIordinary}. For its
$\kappa$-weighted version, we multiply the squared estimates at $s$ and $s-1$ by
$n^2$ and $J^2$, respectively, add them, and use
$\|\kappa v\|_s^2=n^2\|v\|_s^2+J^2\|v\|_{s-1}^2$.
\end{proof}

\begin{lemma}[Dirichlet estimate with the wall weight]\label{rw08:wall}
For the same Dirichlet problem, we have
\begin{equation}
 t\big(\|\rho\kappa\Delta_{m,J}u\|_s+\|\kappa kD_{k,\ScaledRadius} u\|_s\big)
 \lesssim\|\rho\kappa h\|_s .\label{engspin:IIIwall}
\end{equation}
\end{lemma}

\begin{proof}
\emph{Step 1. The constant-coefficient operator.} It suffices to consider small $t_0$, since otherwise
$\rho\ge c(c_0)>0$. We use the distance $z=1-r$ on a collar
$0<z<c\ll c_0$, and set
$A=p+t_0^{-1/2}$ and $q^2=m^2+L^2+il(\lambda-1)/\nu$.
Since $1-R^2\ge c_0$, we have $\Re q\asymp |q|\asymp A$ for the decaying root.
Let $\mathcal L_0=-\nu\partial_z^2+\nu q^2$. Its inverse with zero Dirichlet value
at the wall has the kernel
\[
 (e^{-q|z-z'|}-e^{-q(z+z')})/(2\nu q).
\]
On the half-line, we have $\rho(z)/\rho(z')\le1+C A|z-z'|$, since
$m_b/(p/t_0)^{1/4}=\sqrt{t_0p}$ if $m_b<1$.
Therefore, the kernel $G$ satisfies, for $j=0,1$,
\[
 \frac{\rho(z)}{\rho(z')}\nu A^{2-j}|\partial_z^jG(z,z')|
 \lesssim A(1+A|z-z'|)e^{-cA|z-z'|}.
\]
Its row and column integrals are bounded by
$2\int_0^\infty(1+u)e^{-cu}du$. For $\mathcal L_0 v=h_b$, by
Schur's test and $\nu v''=\nu q^2v-h_b$, we get
\begin{align*}
 \nu\|\rho(v'',Av',A^2v)\|_2&\lesssim\|\rho h_b\|_2,\\
 \nu p\|(v',pv)\|_2
 &\lesssim \frac{p}{A m_b}\|\rho h_b\|_2\lesssim\|\rho h_b\|_2 .
\end{align*}
Here the second line uses $p/A\le\min(1,p\sqrt{t_0})$ and, if
$m_b=(t_0p^3)^{1/4}<1$, $p\sqrt{t_0}/m_b=(t_0p)^{1/4}\le1$.

\emph{Step 2. The radial operator.} Let $\mathcal L_b$ be the original radial operator in the variable
$z=1-r$. On $0<z<c$, we have
\[
 (\mathcal L_b-\mathcal L_0)v=
   \frac{\nu}{1-z}v'
  +\left[\nu m^2\bigl((1-z)^{-2}-1\bigr)+il(2z-z^2)\right]v ,
\]
where $m=n+1\le2p$, $L=\nu/t_0$ and $A=p+t_0^{-1/2}$.
We extend the differences of the coefficients beyond the collar with the same
$L^\infty$ bounds. Since $|(1-z)^{-2}-1|+|2z-z^2|\lesssim c$, we have
\begin{align*}
 \|\rho(\mathcal L_b-\mathcal L_0)v\|_2
 &\lesssim \nu\|\rho v'\|_2+c(\nu m^2+L)\|\rho v\|_2\\
 &\le C(A^{-1}+c)\|\rho\mathcal L_0 v\|_2 .
\end{align*}
We first fix $c$ and then take $t_0$ small enough so that $C(A^{-1}+c)\le1/2$.
By the Neumann series for $I+(\mathcal L_b-\mathcal L_0)\mathcal L_0^{-1}$,
the two bounds of Step~1 also hold for $\mathcal L_b^{-1}$.

\emph{Step 3. Localization.} Let $g(r)=H(r)$ be the source in the original variable. Let $\eta=1$ on $z<c/4$
and $\eta=0$ on $z>c/2$, and let $\widetilde\eta=1$ on $[0,c/2]$ and $\widetilde\eta=0$ on $[3c/4,\infty)$.
For $v=\mathcal L_b^{-1}(\eta g)$, with $g$ expressed in $z$, we have
\[
 g-\mathcal L_b(\widetilde\eta v)
  =(1-\eta)g+
    \nu\bigl[2\widetilde\eta'v'
      +(\widetilde\eta''-(1-z)^{-1}\widetilde\eta')v\bigr].
\]
On the support of $\widetilde\eta'$, we have $\kappa\asymp p$,
$r^{1-2s}\asymp1$ and $\rho\gtrsim_c1$. Therefore,
\begin{align*}
 \|\kappa[\mathcal L_b,\widetilde\eta]v\|_{s}
  &\lesssim_c p\nu\|(v',v)\|_{L^2(c/2,3c/4)}
   \lesssim_c p A^{-1}\|\rho\eta g\|_2,\\
 \|\kappa(1-\eta)g\|_s+p\|\rho\eta g\|_2
  &\lesssim_c\|\rho\kappa g\|_s .
\end{align*}
We apply \eqref{engspin:IIIordinary} with the
$\kappa$ weight to the solution with this residual, and
the two bounds for $\mathcal L_b^{-1}$ to $\widetilde\eta v$,
where $k\asymp\kappa\asymp p$. Returning to
$\ScaledRadius=r/R$, we obtain \eqref{engspin:IIIwall}.
\end{proof}

\subsection{The one-sided estimate at the critical circle}
Let $y=\ScaledRadius^2-1$, so that the critical point is $y=0$ and
$\ScaledRadius\,d\ScaledRadius=dy/2$. By the chain rule, we have
\[
 \partial_{\ScaledRadius}=2\ScaledRadius\partial_y,\qquad
 \partial_{\ScaledRadius}^2+\ScaledRadius^{-1}\partial_{\ScaledRadius}=4(1+y)\partial_y^2+4\partial_y .
\]
In particular, $i(1-\ScaledRadius^2)=-iy$. On a small interval about $y_0$
in the critical annulus, let $a_0=4(1+y_0)$,
$K_0^2=m^2/(1+y_0)+J^2$ and
$P_0=-a_0t\partial_y^2+tK_0^2-iy-\eta$. Then
\[
 P-P_0=-4t(y-y_0)\partial_y^2-4t\partial_y
       +tm^2\big((1+y)^{-1}-(1+y_0)^{-1}\big).
\]
Here $a_0\asymp1$ and $K_0\asymp K$ uniformly on the annulus.
Let $D_K=(\partial_y,K)$ and $d_*=\min(d,K^{-1})$.

\Needspace{7\baselineskip}
\begin{lemma}[The frozen critical-circle resolvent]\label{rw08:frozen}
For the inverse on the extended $y$ line, initially with Schwartz data, we have
\begin{align}
 t(\|M U''\|_2+d_*^{-1}\|M U'\|_2+d_*^{-2}\|MU\|_2)
   &\lesssim\|M P_0 U\|_2,\label{engspin:IIIfrozen}\\
 t\|D_KP_0^{-1}(a'+c)\|_2
   &\lesssim\|a\|_2+d_*\|c\|_2 .\label{engspin:IIIdiv}
\end{align}
\end{lemma}

\begin{proof}
Let $g=P_0U$. In the Fourier variable $\xi$ with the phase $e^{-iy\xi}$,
the multiplication by $-iy$ becomes $\partial_\xi$, so that
the equation is of first order in $\xi$:
\[
 \widehat U'+B'(\xi)\widehat U=\widehat g,\qquad
 B(\xi)=\tfrac13a_0t\xi^3+(tK_0^2-\eta)\xi .
\]
The homogeneous solution $e^{-B(\xi)}$ grows as $\xi\to-\infty$.
Multiplying by $e^B$ and integrating from $-\infty$, we get
\[
 \widehat U(\xi)=\int_{-\infty}^{\xi}E(\xi,\zeta)\widehat g(\zeta)\,d\zeta,
 \qquad E(\xi,\zeta)=e^{B(\zeta)-B(\xi)} .
\]
Only the input frequencies $\zeta\le\xi$ occur. Since $l>0$,
$M$ is nonincreasing, and therefore $M(\xi)\le M(\zeta)$ on this interval.
Let $\ScaledFrequency=d\xi$, $\ScaledSourceFrequency=d\zeta$, $v=\ScaledFrequency-\ScaledSourceFrequency\ge0$ and $\beta=dK$. By
\[
 \int_{\ScaledSourceFrequency}^{\ScaledFrequency} q^2\,dq=\tfrac{v}{3}(\ScaledFrequency^2+\ScaledFrequency \ScaledSourceFrequency+\ScaledSourceFrequency^2)
  =v\big((\ScaledFrequency+\ScaledSourceFrequency)^2/4+v^2/12\big),
\]
we have $|E|\lesssim\exp[-cv(1+\ScaledFrequency^2+\ScaledSourceFrequency^2+\beta^2)-cv^3]$, where the constant is a bound for $\sup_{v\ge0}e^{(1+|\eta|/d)v-cv^3}$.
With $A_{\ScaledFrequency}=1+\ScaledFrequency^2+\beta^2$ and $A_{\ScaledSourceFrequency}=1+\ScaledSourceFrequency^2+\beta^2$, we get
\begin{align*}
 \sup_{\ScaledFrequency}\int_{-\infty}^{\ScaledFrequency}(A_{\ScaledFrequency}+A_{\ScaledSourceFrequency})|E|\,d\ScaledSourceFrequency
 &\lesssim\sup_{\ScaledFrequency}\int_0^\infty(A_{\ScaledFrequency}+v^2)e^{-cA_{\ScaledFrequency}v-cv^3}\,dv\lesssim1,\\
 \sup_{\ScaledSourceFrequency}\int_{\ScaledSourceFrequency}^\infty(A_{\ScaledFrequency}+A_{\ScaledSourceFrequency})|E|\,d\ScaledFrequency
 &\lesssim\sup_{\ScaledSourceFrequency}\int_0^\infty(A_{\ScaledSourceFrequency}+v^2)e^{-cA_{\ScaledSourceFrequency}v-cv^3}\,dv\lesssim1 .
\end{align*}
Here we used $\ScaledSourceFrequency^2\le2\ScaledFrequency^2+2v^2$ in the first line and
$\ScaledFrequency^2\le2\ScaledSourceFrequency^2+2v^2$ in the second. Since $d/d_*=\max(1,\beta)$ and $\mathrm d\zeta=d^{-1}\mathrm d\ScaledSourceFrequency$
(where $d$ on the right is the critical length), the kernel for the left-hand side of
\eqref{engspin:IIIfrozen}, relative to the norm of $M P_0U$, is bounded by
\[
 C A_{\ScaledFrequency}|E|\frac{M(\ScaledFrequency/d)}{M(\ScaledSourceFrequency/d)}\le C A_{\ScaledFrequency}|E|.
\]
For a source $a'+c$, the factors for $a$ and for $d_* c$ in
$tD_KP_0^{-1}$ are bounded, respectively, by
\[
 (\ScaledFrequency^2+\beta^2)^{1/2}|\ScaledSourceFrequency|,\qquad
 (\ScaledFrequency^2+\beta^2)^{1/2}\max(1,\beta),
\]
and each of them is at most $C(A_{\ScaledFrequency}+A_{\ScaledSourceFrequency})$. By Schur's test, we obtain both inequalities.
Since
$M(\xi)\ge K/(K^2+\xi^2)^{1/2}$ and $d_*^{-1}\ge K$, we also obtain
\[
 tK\|D_KU\|_2\le t\|M(K^2-\partial_y^2)U\|_2\lesssim\|MP_0U\|_2 .
\]
At fixed parameters $M$ is bounded below by a positive constant. By density the inverse thus extends to $L^2$ data in \eqref{engspin:IIIfrozen} and to $a,c\in L^2$ in \eqref{engspin:IIIdiv}.
\end{proof}

\begin{lemma}[Rough data on the critical circle and its complement]
\label{rw08:mixed}
For the scaled Dirichlet solution with an arbitrary source $h$ of finite
norm $B(h)$, we have
\[
 t(Z_o+Z_c)\le C B(h).
\]
\end{lemma}
\begin{proof}
\emph{Step 1. The coefficients on a patch.} In a critical patch, we have
\[
Pu=-4t(1+y)U''-4tU'+t[m^2/(1+y)+J^2]U-iyU-\eta U .
\]
We take patches of width $a\ll1$ and extend the differences in the
coefficients of $tU''$ and $tK^2U$ by smooth compactly supported functions
of size $Ca$ with derivatives bounded by $C_a$. In fact,
\[
 \frac{m^2}{K^2}\left|\frac1{1+y}-\frac1{1+y_0}\right|
 \lesssim a,\qquad m=n+1\le2K .
\]
For each such normalized coefficient $c$, we claim that
\[
 \|[M,c]U''\|_2\le C_a\|M U'\|_2,\qquad
 \|M(cU)\|_2\le C_a\|MU\|_2 .
\]
Indeed, we have $M(\xi+h)/M(\xi)\le1+|h|/K$ and
$|\xi|\,|M(\xi+h)/M(\xi)-1|\le C|h|(1+|h|/K)$, where
we integrate $(\log M)'$ between $\xi$ and $\xi+h$ if $|h|<|\xi|/2$, and use the first bound if $|h|\ge|\xi|/2$. In the Fourier
variables, we get
\begin{align*}
 \widehat{[M,c]U''}(\eta)
 &=-(2\pi)^{-1/2}\int \widehat c(\eta-\xi)
      \left(\frac{M(\eta)}{M(\xi)}-1\right)\xi^2 M(\xi)\widehat U(\xi)\,d\xi,\\
 \|[M,c]U''\|_2
 &\lesssim \big\|\,|h|(1+|h|/K)\widehat c(h)\big\|_1\,\|MU'\|_2 .
\end{align*}
Here we use the unitary Fourier transform of Section~\ref{engfr:section}, with input frequency $\xi$ and $h=\eta-\xi$. Since $d_*\le d\le\beta$, the errors in the coefficients of $U''$, $U'$ and $U$ in \eqref{engspin:IIIfrozen} contribute at most $Ca+C_a d$, $C d$ and $C_a(Kd)^2$, respectively. Therefore, the relative error in the frozen estimate is bounded by
\[
 Ca+C_a d+Cd+C_a\beta^2,\qquad d\le\beta .
\]
We take $a>0$ with $Ca\le1/4$ and then $\beta_0=\beta_0(a)>0$ so that
the three remaining terms are at most $1/4$ for $\beta\le\beta_0$.
By the Neumann series, the extended operator on each patch is invertible
and satisfies \eqref{engspin:IIIfrozen} with the extended operator in place of $P_0$.

\emph{Step 2. Localization.} If $\beta>\beta_0$, then
$M\ge c(\beta_0)$, and Lemma~\ref{rw08:wall} suffices.
If $\beta\le\beta_0$, we decompose $\theta h$ on the finitely many patches,
solve each extended equation, and multiply the solution by a cutoff supported on a slightly
wider patch where the coefficients agree. The terms with derivatives of the cutoff are bounded by
$Ct(|U'|+|U|)$ in the ordinary $L^2$ norm, and therefore by the gradient estimate following from \eqref{engspin:IIIfrozen}. By the same ratio bound, smooth cutoffs and $\kappa/K$ on the ring are bounded multipliers in
the $M$ norm. We apply \eqref{engspin:IIIwall} to these terms
and to $(1-\theta)h$, which gives the
bounds for the global unweighted gradient and for the localized second derivative.
We also apply \eqref{engspin:IIIwall} to $(1-\theta)u$. For any cutoff $\zeta$ on the ring, we have
\[
 [P,\zeta]U=-8t(1+y)\zeta'U'
               -4t\big((1+y)\zeta''+\zeta'\big)U .
\]
Thus, for $U$ equal to the full solution on the ring,
\[
 \|\kappa[P,\zeta]U\|_s\lesssim tK\|D_KU\|_{2,\mathrm{ring}}
 \lesssim t\|\kappa kD_{k,\ScaledRadius}u\|_s\lesssim B(h).
\]
On the support of $\theta$, $\rho\gtrsim1$ by the fixed separation from the wall and $p/t_0\ge1$. Hence the wall estimate also controls the critical Laplacian of the residual solution after applying $M$, since $M\le1$.
The estimate on the complement gives the exterior Laplacian in $Z_o$, and the estimate on the ring gives $Z_c$.
\end{proof}

\subsection{Differentiable forcing near the critical circle}
We write $h=h_c+h_e$, where $h_c$ is supported strictly inside
$\{\theta=1\}$ and $h_e$ vanishes in a smaller neighborhood of $y=0$.
Since $K\ge1$, the terms with derivatives of the fixed cutoffs are bounded by the corresponding data norms.

\begin{lemma}[Columns of the frozen inverse]\label{detail:helical-columns}
Let $U=P_0^{-1}g$ on the extended patch, let $dK=\beta\le1$, and let
$\|g\|_{H^j_K}=\|(K^2+\xi^2)^{j/2}\widehat g\|_2$. Then
\begin{align}
 t^{1/2}\|D_KU\|_2&\lesssim K^{-1/2}\|g\|_{H^1_K},
 \label{detail:helical-column-gradient}\\
 tK\|M(U'',K^2U)\|_2
 &\lesssim\sqrt{tK}\,\|g\|_{H^2_K},\label{engspin:IIIsecond}\\
 tK\|M(U'',K^2U)\|_2&\lesssim dK\|g\|_{H^1_K}.
 \label{engspin:IIIthird}
\end{align}
\end{lemma}
\begin{proof}
\emph{Step 1. The first derivatives.} We use the kernel $E$ of Lemma~\ref{rw08:frozen}. For $\xi\ge\zeta$, let
$h=\xi-\zeta$ and $I=t\int_\zeta^\xi(a_0q^2+K_0^2)\,dq$.
By $I\gtrsim th^3$ and $|\eta|/d\lesssim1$, we have
\[
 |E|^2=e^{-2I+2\eta h}\lesssim e^{-I-c(dh)^3},\qquad
 -\partial_\xi e^{-I}=t(a_0\xi^2+K_0^2)e^{-I}.
\]
Since $\xi^2\le2\zeta^2+2h^2$ and
$\sup_{h\ge0} h^2e^{-c(dh)^3}\lesssim d^{-2}$, integrating in $\xi$, we get
\begin{align}
 \int_\zeta^\infty(\xi^2+K^2)|E|^2\,d\xi&\lesssim t^{-1},&
 \int_\zeta^\infty\xi^4|E|^2\,d\xi
 &\lesssim t^{-1}(\zeta^2+d^{-2}).\label{engspin:IIIcolumns}
\end{align}
By Minkowski's inequality and the Cauchy--Schwarz inequality, we obtain
\[
 \|D_KU\|_2\lesssim t^{-1/2}\int|\widehat g(\zeta)|\,d\zeta
 \le (\pi/(tK))^{1/2}C\|g\|_{H^1_K}.
\]

\emph{Step 2. Proof of \eqref{engspin:IIIsecond}.} We split the output at $\xi=0$. If $\xi\le0$,
then $|\xi|\le|\zeta|$. If $\xi>0$, by the definition of the multiplier,
we have $M(\xi)\xi^2\lesssim K(|\xi|+d\xi^2)$. By
\eqref{engspin:IIIcolumns}, we get
\begin{align*}
 tK\|M(\xi)\xi^2\widehat U\|_{L^2(\xi\le0)}
 &\lesssim \sqrt t K\int |\zeta|\,|\widehat g(\zeta)|\,d\zeta,\\
 tK\|M(\xi)\xi^2\widehat U\|_{L^2(\xi>0)}
 &\lesssim \sqrt t K^2\int(1+d|\zeta|)|\widehat g(\zeta)|\,d\zeta .
\end{align*}
We apply the Cauchy--Schwarz inequality with the $H^2_K$ norm of $g$ and use
\[
 \left(\int\frac{\zeta^2\,d\zeta}{(K^2+\zeta^2)^2}\right)^{1/2}
 \lesssim K^{-1/2},\qquad
 \left(\int\frac{(1+d|\zeta|)^2\,d\zeta}{(K^2+\zeta^2)^2}\right)^{1/2}
 \lesssim K^{-3/2}(1+dK).
\]
The term $K^2U$ is bounded by \eqref{detail:helical-column-gradient} and
$K\|g\|_{H^1_K}\le\|g\|_{H^2_K}$. This proves \eqref{engspin:IIIsecond}.

\emph{Step 3. Proof of \eqref{engspin:IIIthird}.} Let $\ScaledFrequency=d\xi$ and $\ScaledSourceFrequency=d\zeta$. Divided
by $dK$, the kernel acting on the $H^1_K$ data in the scaled frequencies is
bounded by $|E|$ times
\[
 F(\ScaledFrequency,\ScaledSourceFrequency)=\frac{(\ScaledFrequency^2+\beta^2)M(\ScaledFrequency/d)}{(\ScaledSourceFrequency^2+\beta^2)^{1/2}},\qquad \ScaledSourceFrequency\le \ScaledFrequency .
\]
We have
\[
 F(\ScaledFrequency,\ScaledSourceFrequency)\le
 \begin{cases}
 (\ScaledFrequency^2+\beta^2)^{1/2}, & \ScaledFrequency<0,\quad |\ScaledSourceFrequency|\ge|\ScaledFrequency|,\\
 (\ScaledFrequency^2+\beta^2)^{1/2}, & 0\le \ScaledFrequency\le1,\quad
         M(\ScaledFrequency/d)=\beta/(\ScaledFrequency^2+\beta^2)^{1/2},\\
 \ScaledFrequency^2+\beta^2, & \ScaledFrequency>1,\quad M(\ScaledFrequency/d)\le\beta .
 \end{cases}
\]
Each of these bounds is at most $C(1+\ScaledFrequency^2+\ScaledSourceFrequency^2+\beta^2)$. Therefore, the two Schur integrals of
Lemma~\ref{rw08:frozen} are uniformly bounded, and the lemma follows.
\end{proof}

\begin{lemma}[First derivatives for the variable patch]\label{detail:helical-patch}
Let $g$ be supported on one patch strictly inside $\{\theta=1\}$, and
let $a$ be its width. If $a$ and then $dK$ are small enough, the extended
equation with variable coefficients has a solution $U$ with
\[
 \|D_K U\|_2\lesssim(tK)^{-1/2}\|g\|_{H^1_K}.
\]
\end{lemma}
\begin{proof}
We write the extended operator as $P_j=P_0+t(c_2\partial_y^2+c_1\partial_y+c_0)$.
By the Taylor expansion of $4(1+y)$ and $m^2/(1+y)$, the extensions
in Lemma~\ref{rw08:mixed} satisfy
\[
 \|c_2\|_\infty\lesssim a,\quad
 \|c_1\|_\infty+\|c_2'\|_\infty\le C_a,\quad
 \|c_0\|_\infty\lesssim aK^2.
\]
For any function $V$, let $A=t c_2V'$ and
$B=t[(c_1-c_2')V'+c_0V]$. By
\eqref{engspin:IIIdiv}, we have
\begin{align*}
 t\|D_KP_0^{-1}(P_j-P_0)V\|_2
 &=t\|D_KP_0^{-1}(A'+B)\|_2\\
 &\lesssim\|A\|_2+d_*\|B\|_2
 \le Ct(a+C_a d_*+aKd_*)\|D_KV\|_2 .
\end{align*}
By $Kd_*\le1$ and $d_*\le d\le dK$, we can take $a$ and then $dK$ small enough so that the
factor after $t$ is at most $1/2$. The bound follows from the Neumann series and
\eqref{detail:helical-column-gradient}.
\end{proof}

\begin{lemma}[Differentiable data supported in the critical ring]
\label{rw08:smoothcore}
Let $Pu=h_c$, where $h_c$ is supported in the fixed inner ring used in the partition above.
Then we have
\[
 t Z_o\lesssim\sqrt{tK}\,G_1,\qquad
 t(Z_o+Z_c)\lesssim\min\{\sqrt{tK}\,G_2,dG_3\},
\]
where the data norms are those of $h_c$.
\end{lemma}
\begin{proof}
On the ring, we have $G_1\asymp G_3\asymp K\|h_c\|_{H^1_K}$ and
$G_2\asymp\|h_c\|_{H^2_K}$. If $dK\ge\beta_0$, then
$K^{-1}\lesssim\min(\sqrt{tK},d)$, and we apply Lemma~\ref{rw08:mixed}
with $B(h_c)\lesssim K\|h_c\|_2$.

Let $dK<\beta_0$. We write $h_c=\sum_j g_j$ for a smooth finite
partition into patches, and choose $\zeta_j=1$ on $\operatorname{supp}g_j$ with
$\operatorname{supp}\zeta_j\Subset\{\theta=1\}$.

\emph{Step 1. The bound for $Z_o$.} Let $P_jU_j=g_j$, as in Lemma~\ref{detail:helical-patch}, and let
$v=\sum_j\zeta_jU_j$. On the support of each $\zeta_j$, we have $P=P_j$, and therefore
\begin{align*}
 Pv-h_c &=\sum_j[P,\zeta_j]U_j,&
 B(Pv-h_c)&\lesssim tK\sum_j\|D_K U_j\|_2,\\
 t Z_o(v)&\lesssim tK^2\sum_j\|D_K U_j\|_2
                  \lesssim \sqrt{tK}\,G_1 .
\end{align*}
Here we used $(1-\theta)\Delta v=0$. Applying Lemma~\ref{rw08:mixed} to $u-v$,
we get $t Z_o(u)\lesssim\sqrt{tK}\,G_1$.

\emph{Step 2. The bound for $Z_o+Z_c$.} We use instead the frozen solutions $U_j=P_{0,j}^{-1}g_j$, and we again set
$v=\sum_j\zeta_jU_j$. Then
\[
 Pv-h_c=\sum_j[P,\zeta_j]U_j+
 t\sum_j\zeta_j(c_{2,j}U_j''+c_{1,j}U_j'+c_{0,j}U_j).
\]
For the term with $U_j''$, by the claim in the proof of Lemma~\ref{rw08:mixed}, we have
\[
 \|M(\zeta_j c_{2,j}U_j'')\|_2
 \le\|\zeta_j c_{2,j}\|_\infty\|MU_j''\|_2+
          \|[M,\zeta_j c_{2,j}]U_j''\|_2
 \lesssim_a\|MU_j''\|_2+\|U_j'\|_2 .
\]
Therefore, both $B(Pv-h_c)$ and $t(Z_o(v)+Z_c(v))$ are bounded by
\[
 C_a\sum_j\left[tK\|M(U_j'',K^2U_j)\|_2
                         +tK^2\|D_KU_j\|_2\right].
\]
By Lemma~\ref{detail:helical-columns}, the first term is bounded by both data norms. For the second term, we have
\[
 tK^2\|D_KU_j\|_2
 \lesssim\sqrt{tK}\,K\|g_j\|_{H^1_K}
 \le\min\big(\sqrt{tK}\|g_j\|_{H^2_K},\,d K\|g_j\|_{H^1_K}\big).
\]
Here the last inequality uses $t=d^3$ and $dK\le1$. Applying Lemma~\ref{rw08:mixed}
to $u-v$ and summing the finitely many patch norms, we complete the proof.
\end{proof}

\subsection{Noncritical annuli and the physical wall}
We divide the remaining source $h_e$ into smooth dyadic annuli $\ScaledRadius\asymp R_{\mathrm a}$
with bounded overlap after enlargement, on which $|1-\ScaledRadius^2|\asymp
b_{R_{\mathrm a}}=1+R_{\mathrm a}^2$ and the derivatives of order $j$ of the cutoffs are bounded by $C_jR_{\mathrm a}^{-j}$.
At $R_{\mathrm a}\asymp1$, a fixed finite subdivision suffices. Let $h_{R_{\mathrm a}}$ be the
localized source, let $k_{R_{\mathrm a}}=(n^2/R_{\mathrm a}^2+J^2)^{1/2}$, and let the subscript $R_{\mathrm a}$ in
the data norms denote one enlarged annulus. The cutoffs preserve the
sums of the squares, since $R_{\mathrm a}^{-1}\le k_{R_{\mathrm a}}$. We estimate each residual in the ordinary norm, so that we can sum over the annuli by the finite overlap.

\begin{lemma}[Local approximation away from the critical circle]
\label{rw08:annuli}
For each noncritical annulus and either choice of the data norm, there is a smooth
approximation $v_{R_{\mathrm a}}$ supported on its enlargement with
\[
 \|\kappa(Pv_{R_{\mathrm a}}-h_{R_{\mathrm a}})\|_s+
 t\|\kappa(\Delta_{m,J}v_{R_{\mathrm a}},kD_{k,\ScaledRadius} v_{R_{\mathrm a}})\|_s
 \le
 \begin{cases}
 C\sqrt{tK}\,G_{1,R_{\mathrm a}}, &\text{for $G_1$ data},\\
 C d\,G_{3,R_{\mathrm a}}, &\text{for $G_3$ data}.
 \end{cases}
\]
The approximation can have a nonzero wall value only if its support
contains the wall $\ScaledRadius=S$.
\end{lemma}

\begin{proof}
\emph{Step 1. The two cases.} For $G_1$ (and hence for $G_2$), let
\[
 B_{R_{\mathrm a}}=R_{\mathrm a}^{1-s}/k_{R_{\mathrm a}},\qquad C_{R_{\mathrm a}}=tR_{\mathrm a}^{1-s}k_{R_{\mathrm a}}/b_{R_{\mathrm a}} .
\]
On $\ScaledRadius\asymp R_{\mathrm a}$, we have $\kappa\asymp R_{\mathrm a}k_{R_{\mathrm a}}$, and therefore
\[
 \|\kappa h_{R_{\mathrm a}}\|_s\lesssim
       \min\{B_{R_{\mathrm a}}G_{1,R_{\mathrm a}},\,k_{R_{\mathrm a}}^{-1}G_{3,R_{\mathrm a}}\}.
\]
For the $G_1$ data, we take $v_{R_{\mathrm a}}=0$ if $B_{R_{\mathrm a}}\le C\sqrt{tK}$. Otherwise, we have
\begin{align*}
 B_{R_{\mathrm a}} C_{R_{\mathrm a}}&=tR_{\mathrm a}^{2-2s}/(1+R_{\mathrm a}^2)\le t,\qquad
 C_{R_{\mathrm a}}\le t/B_{R_{\mathrm a}}\lesssim\sqrt{t/K},\\
 k_{R_{\mathrm a}}^2t/b_{R_{\mathrm a}}&=C_{R_{\mathrm a}}/B_{R_{\mathrm a}}\lesssim K^{-1}.
\end{align*}
For the $G_3$ data, we take $v_{R_{\mathrm a}}=0$ if $k_{R_{\mathrm a}}^{-1}\le Cd$. Otherwise, we have
$k_{R_{\mathrm a}}^2t/b_{R_{\mathrm a}}\lesssim t/d^2=d\le1$.
Thus, if $v_{R_{\mathrm a}}\ne0$, the length
$\ell=c\sqrt{t/b_{R_{\mathrm a}}}$ satisfies $\ell\lesssim c/k_{R_{\mathrm a}}\le cR_{\mathrm a}$, and
we take $c$ small enough so that a mollification at the scale $\ell$ stays on the enlarged annulus.

\emph{Step 2. The approximation.} Let $h_a$ be the mollification of $h_{R_{\mathrm a}}$ at the scale $\ell$, with the even extension
across the wall, and let $v_{R_{\mathrm a}}=v=h_a/A(\ScaledRadius)$ with
$A=i(1-\ScaledRadius^2)-\eta$. On this annulus, we have $|A|\asymp b_{R_{\mathrm a}}$ and
$|A^{(j)}|\lesssim b_{R_{\mathrm a}}/R_{\mathrm a}^j$ for $j=1,2$.
Let $b=1/A$. Differentiating twice and using $k_{R_{\mathrm a}}\ge R_{\mathrm a}^{-1}$, we get
\begin{align*}
 \Delta_{m,J}(b h_a)
  &= b h_a''+(2b'+b/\ScaledRadius)h_a'
       +(b''+b'/\ScaledRadius-(m^2/\ScaledRadius^2+J^2)b)h_a,\\
 \|\Delta_{m,J}v\|+\|kD_{k,\ScaledRadius} v\|
  &\lesssim b_{R_{\mathrm a}}^{-1}
        (\|h_a''\|+k_{R_{\mathrm a}}\|h_a'\|+k_{R_{\mathrm a}}^2\|h_a\|),\\
 Pv-h_{R_{\mathrm a}}&=h_a-h_{R_{\mathrm a}}-t\Delta_{m,J}v .
\end{align*}
For a mollifier $\psi_\ell$ of integral one, by
$h_a-h_{R_{\mathrm a}}=\int\psi_\ell(z)(h_{R_{\mathrm a}}(\cdot-z)-h_{R_{\mathrm a}})\,dz$ and
$h_a''=\psi_\ell'*h_{R_{\mathrm a}}'$, we have
\[
 \|h_a-h_{R_{\mathrm a}}\|\lesssim\ell\|h_{R_{\mathrm a}}'\|,\qquad
 \|h_a'\|+\ell\|h_a''\|\lesssim\|h_{R_{\mathrm a}}'\| .
\]
The powers of $\ScaledRadius$ in the norms are comparable to the corresponding powers of
$R_{\mathrm a}$ on the enlarged annulus. For the $G_1$ data, the ordinary norms of
$\kappa(h_a-h_{R_{\mathrm a}})$ and $t\kappa(\Delta_{m,J}v,kD_{k,\ScaledRadius} v)$ are at most
\[
 C\big[R_{\mathrm a}^{1-s}\ell+C_{R_{\mathrm a}}+tR_{\mathrm a}^{1-s}/(b_{R_{\mathrm a}}\ell)\big]G_{1,R_{\mathrm a}}
 \lesssim\sqrt{tK}\,G_{1,R_{\mathrm a}},
\]
since $R_{\mathrm a}^{1-s}/\sqrt{b_{R_{\mathrm a}}}\le1$. For the $G_3$ data, they are at most
\[
 C[\ell+tk_{R_{\mathrm a}}/b_{R_{\mathrm a}}+t/(b_{R_{\mathrm a}}\ell)]G_{3,R_{\mathrm a}}\lesssim dG_{3,R_{\mathrm a}}.
\]
Here we used the bounds for the mollification,
$k_{R_{\mathrm a}} R_{\mathrm a}\ge1$ and $m\le2n$. Since $M\le1$ and $dy\asymp d\ScaledRadius$ on the support of
the critical cutoff, the same bounds hold for the mixed norm.
\end{proof}

\Needspace{8\baselineskip}
\begin{lemma}[Wall correction for differentiable forcing]\label{rw08:lift}
For each approximation of Lemma~\ref{rw08:annuli} whose support contains $\ScaledRadius=S$,
there is a smooth $v_b$ with $v_b(S)=v_{R_{\mathrm a}}(S)$ and
\[
 t\|\kappa k D_{k,\ScaledRadius} v_b\|_s+
 \|\rho\kappa(t\Delta_{m,J}v_b,A v_b)\|_s
 \le
 \begin{cases}
 C\sqrt{tK}\,G_{1,R_{\mathrm a}}, &\text{for $G_1$ data},\\
 C d\,G_{3,R_{\mathrm a}}, &\text{for $G_3$ data}.
 \end{cases}
\]
Here $A(\ScaledRadius)=i(1-\ScaledRadius^2)-\eta$, and $v_b$ is supported away from the critical
ring. If $v_{R_{\mathrm a}}=0$, no correction is needed.
\end{lemma}

\begin{proof}
\emph{Step 1. The correction.} On an annulus which contains the wall, we have $R_{\mathrm a}\asymp S$,
and if $v_{R_{\mathrm a}}\ne0$, then $\ell\asymp\sqrt t/S$ and $k_S\ell\lesssim1$.
For a smooth compactly supported cutoff $\chi$ with $\chi(0)=1$, let
\[
 b_\ell(\ScaledRadius)=\chi((S-\ScaledRadius)/\ell),\qquad
 v_b=\frac{h_a(S)}{A(S)}\,b_\ell,\qquad
 (v_{R_{\mathrm a}}-v_b)(S)=0 .
\]
Here $A(S)\ne0$, since $S^2-1\ge c_0 S^2$.
We choose the support of the correction inside the wall collar, which is separated
from the support of the critical cutoff by $R^2\le1-c_0$.

\emph{Step 2. The wall value.} Let $I_S=[S-c/k_S,S]$ with $c=c(c_0)$ fixed, and let $I_S^+$ also contain the support needed for the mollification. By $k_S\ell\lesssim1$, the even extension and the $L^1$ bound for the mollifier, we have
\[
 \|h_a\|_{L^2(I_S)}\lesssim\|h_{R_{\mathrm a}}\|_{L^2(I_S^+)},\qquad
 \|h_a'\|_{L^2(I_S)}\lesssim\|h_{R_{\mathrm a}}'\|_{L^2(I_S^+)} .
\]
We average the identity $h_a(S)=h_a(z)+\int_z^S h_a'(v)\,dv$ over $I_S$. Since $\ScaledRadius\asymp S$ and $k\asymp k_S$ on $I_S$, we get
\begin{align*}
 |h_a(S)|&\lesssim k_S^{1/2}\|h_{R_{\mathrm a}}\|_{L^2(I_S^+)}
     +k_S^{-1/2}\|h_{R_{\mathrm a}}'\|_{L^2(I_S^+)},\\
 G_{1,R_{\mathrm a}}&\gtrsim S^{1/2}k_S
      (k_S\|h_{R_{\mathrm a}}\|_{L^2(I_S^+)}+\|h_{R_{\mathrm a}}'\|_{L^2(I_S^+)}),\\
 G_{3,R_{\mathrm a}}&\gtrsim S^{1/2-s}(S k_S)
      (k_S\|h_{R_{\mathrm a}}\|_{L^2(I_S^+)}+\|h_{R_{\mathrm a}}'\|_{L^2(I_S^+)}).
\end{align*}
Substituting the last two lines into the first, we obtain
\[
 |h_a(S)|\lesssim S^{-1/2} k_S^{-3/2}G_{1,R_{\mathrm a}},\qquad
 |h_a(S)|\lesssim S^{s-1/2}(S k_S)^{-1}k_S^{-1/2}G_{3,R_{\mathrm a}}.
\]
Here the interval may be shrunk by a fixed factor depending on $c_0$.

\emph{Step 3. The estimates.} Since the width of the correction in the original variable is $O(\sqrt{t_0})$,
the wall weight satisfies $\rho\lesssim m_b$ on its support,
where $m_b=\min(1,(t k_S^3/S)^{1/4})$. We also have
$\|b_\ell^{(j)}\|_{L^2(d\ScaledRadius)}=\ell^{1/2-j}\|\chi^{(j)}\|_{L^2(\mathbb R_+)}$.
By $|A(S)|\asymp S^2$ and the first bound for $h_a(S)$, the norms
$t\|\kappa k D_{k,\ScaledRadius} v_b\|_s$ and
$\|\rho\kappa(t\Delta_{m,J}v_b,A v_b)\|_s$ are bounded, respectively, by
\[
 C t^{3/4}S^{-s-1/2}k_S^{1/2}G_{1,R_{\mathrm a}},\qquad
 C t^{1/4}S^{1/2-s}k_S^{-1/2}m_bG_{1,R_{\mathrm a}}.
\]
By $m_b\le(tk_S^3/S)^{1/4}$, $K\ge1$ and $k_S\le K$, the ratios of these two coefficients to $\sqrt{tK}$ satisfy
\[
 t^{1/4}S^{-s-1/2}\sqrt{k_S/K}\le1,\qquad
 t^{-1/4}S^{1/2-s}\frac{m_b}{\sqrt{k_SK}}
 \le S^{1/4-s}\frac{k_S^{1/4}}{\sqrt K}\le1 .
\] By the second bound for $h_a(S)$, the same two norms are bounded by
\[
 C t^{3/4}S^{-3/2}k_S^{1/2}G_{3,R_{\mathrm a}},\qquad
 C t^{1/4}S^{-1/2}k_S^{-1/2}m_bG_{3,R_{\mathrm a}}.
\]
For these data, we have $k_S\lesssim1/d$, so that the first coefficient is $O(d)$
and the second is at most $Ct^{1/2}S^{-3/4}k_S^{1/4}\lesssim d$. This completes the proof of the lemma.
\end{proof}

\begin{proof}[Proof of Proposition~\ref{engspin:prop}]
\emph{Step 1. The scaled estimates.} The estimate for rough sources is Lemma~\ref{rw08:mixed}, and
the critical part of each smooth source is estimated in Lemma~\ref{rw08:smoothcore}.
For the exterior part, let
\[
 v_e=\sum_{R_{\mathrm a}}(v_{R_{\mathrm a}}-v_{b,R_{\mathrm a}}),\qquad
 P(u_e-v_e)=h_e-Pv_e,\qquad (u_e-v_e)(S)=0 ,
\]
where $v_{b,R_{\mathrm a}}=0$ on interior annuli. The sum is finite for the approximating sources vanishing near zero. By the finite overlap, the ordinary residuals of
Lemma~\ref{rw08:annuli} have square-summable norms, and the support of the critical
cutoff meets only finitely many of the enlarged annuli. The wall residual
is bounded by Lemma~\ref{rw08:lift}.
Applying Lemma~\ref{rw08:mixed} to $h_e-Pv_e$, we obtain
\eqref{engspin:normalized}, uniformly as $S\to\infty$.

\emph{Step 2. The change of scale.} Let $G_{2,r}$ and $G_{3,r}$ denote the same
data norms of $H$ in the original variable $r$. By
$h(\ScaledRadius)=H(R\ScaledRadius)/(LR^2)$, $k_{\ScaledRadius}=R k_r$ and $\ScaledRadius\,d\ScaledRadius=R^{-2}r\,dr$, we have
\[
 G_2=\frac{G_{2,r}}{LR},\qquad G_3=\frac{G_{3,r}}{LR^{2-s}},\qquad
 B(h)=\frac{\mathcal B(\kappa H)}{LR^{3-s}} .
\]
Therefore, $LR^{3-s}\sqrt{tK}\,G_2=\Gamma_s G_{2,r}$ and
$LR^{3-s}dG_3=RdG_{3,r}=bG_{3,r}$. The same calculation applies to
$G_1$, and by $LR^{3-s}t=\nu R^{-1-s}$, we get the weighted derivatives on
the left-hand side of \eqref{engspin:IIIest}.

In particular, for the force $H_3$ with one weighted derivative, the critical part of \eqref{engspin:IIIest} in the variable $v=r^2$ is
\[
 \big\|m_v(D_v)\big[\theta\kappa\Delta_{m,l}f\big]\big\|_{L^2(dv)}
 \lesssim_s \frac{R^s b}{\nu}\|\kappa D_k H_3\|_s
 =R^{s-1/3}\nu^{-2/3}L^{-1/3}\|\kappa D_k H_3\|_s
\]
if $H_1=H_2=0$. For the derivative away from the critical annulus, we use the ordinary radial estimate above.

\emph{Step 3. Existence.} For fixed parameters, the Dirichlet resolvent is compact on the finite
disk, and by Lemma~\ref{rw08:ordinary}, the kernel is trivial. By the Fredholm alternative,
there is a unique solution for smooth sources. Since $M$ and $\rho$ have positive
lower bounds for fixed parameters, ordinary weighted $L^2$ approximation
suffices for $H_1$. For $H_2,H_3$, take a smooth cutoff $\xi_a$ equal to zero on
$r<a$ and to one on $r>2a$, with $|\xi_a^{(j)}|\lesssim r^{-j}$ for $j=1,2$.
On $I_a=(a,2a)$ we use $k\ge1/r$ to obtain
\begin{align*}
 \|(\xi_a'H_2',\xi_a''H_2,k\xi_a'H_2)\|_*
 &\lesssim\|(kH_2',k^2H_2)\|_{*,I_a},\\
 \|\kappa\xi_a'H_3\|_s&\lesssim\|\kappa kH_3\|_{s,I_a}.
\end{align*}
Both right-hand sides tend to zero. For the estimate involving only $G_1$
the term $k\xi_a'H_2$ suffices. We can now approximate up to the wall in
the corresponding Sobolev norms without imposing zero traces there.
\end{proof}

\section[The clamped problem and pressure]{The clamped interior problem and the velocity pressure feedback}\label{eic:section}
The auxiliary solution $\Phi_a$ of Section~\ref{engin:section}
vanishes at the wall, but its slope at the wall is determined by the force.
Let $\Phi_b$ be a homogeneous solution with $\Phi_b(1)=0$ and
$(T\Phi_b)(1)=1$. We correct the slope by a multiple of $\Phi_b$:
\[
 \Phi=\Phi_a+c\Phi_b,\qquad
 0=\Phi'(1)=\Phi_a'(1)+c\Phi_b'(1),\qquad
 c=-\Phi_a'(1)/\Phi_b'(1).
\]
At low and intermediate frequencies, we estimate the numerator and the
denominator of $c$. At high angular frequency, we estimate the clamped solution directly by the energy
method in Lemma~\ref{rw09:largep}.
Throughout this section, we assume that $n\ge1$, $s=1/2$, $L=|l|\ge\ell_0$ and $R^2=\Re\lambda\le1-c_0$ satisfy the bounds of Section~\ref{engin:section}.
We take $\nu$ sufficiently small in terms of $c_0$ and $\ell_0$. In particular,
$\nu/L\le\nu/\ell_0$ and $\nu L\le\sqrt{\nu}$, since $\nu L^2\le R\le1$.
In the original radial coordinate $r$, let $D_k=(\partial_r,k)$, where
$k=\kappa/r$ and $\kappa^2=n^2+L^2r^2$, and let $K=\kappa(R)$ and $p=\kappa(1)$. We set
\[
 t_0=\nu/L,\quad t=t_0/R^4,\quad d=t^{1/3},\quad b=Rd,
 \quad A=R^{-s}\sqrt{\nu LK},\qquad \Gamma=A/L.
\]
Let $\mathcal B$ denote the norm of the divergence flux in the original variables,
$\|\rho(1-\theta)q\|_s+R^{-s}\|\theta q\|_M$. In the notation of
Sections~\ref{engfr:section} and~\ref{engin:section}, we use
\[
 \|\theta q\|_M=R\|M(D_y)(\theta q)\|_{L^2(dy)},\qquad
 y=r^2/R^2-1,\qquad r\,dr=(R^2/2)\,dy .
\]
Thus the coefficient of the Fourier norm in $\mathcal B$ is $R^{1-s}$. In the original variables we set
\[
 U=\mathcal H_n\Phi=r\Delta_{n-1,l}(\Phi/r),\qquad W=T\Phi,\qquad
 \mathcal P=-\nu T\mathcal H_n+il(\lambda-r^2)T+4iln^2/\kappa^2 .
\]
For a decomposition of $\Phi$, let
\[
 X_1=A\|D_k\Phi_1\|_*,\qquad X_2=R^{-s}LbK\|\Phi_2\|_*,
 \qquad \Phi=\Phi_1+\Phi_2 .
\]
The function $\Phi_2$ is supported in a fixed enlargement of the critical
annulus separated from the wall and the axis, whose width is a fixed fraction
of $R$. We define $\mathcal X(\Phi)=\inf(X_1+X_2)+\nu\mathcal B(W')+
\nu\|kW\|_s$, where the infimum is taken over all such decompositions.
\begin{proposition}[Clamped interior estimate]\label{rw09:clamped}
For data regular at the axis and the parameters
above, the unique solution with $\Phi(1)=\Phi'(1)=0$ satisfies
\begin{equation}\label{eic:poloidal}
 \mathcal X(\Phi)+\nu\sqrt p\,|W(1)|
 \lesssim\mathcal B(F_1,F_2/k)+\Gamma\|\kappa^{-1}D_kF_3\|_*+b\|F_4\|_s,
\end{equation}
where $\mathcal P\Phi=F_1'+F_2+F_3+F_4$.
If the source is $F_3$ or $F_4$ alone, we can take $\Phi_2=0$. The
constant is uniform in $p,R,L,\nu$, and the force may have a nonzero trace.
\end{proposition}
\subsection{The outgoing slope of an auxiliary solution}
Let $H=(p+t_0^{-1/2})^{-1}$, $m=\rho(1)=\min(1,(t_0p^3)^{1/4})$ and
$T_b=\nu m H^{-3/2}$. Distinguishing the cases $p\sqrt{t_0}\ge1$, $p\sqrt{t_0}<1\le t_0p^3$ and
$t_0p^3<1$, we have
\[
 T_b\asymp\nu p^{3/2}+\min(\sqrt{\nu L}\,p^{3/4},(\nu L^3)^{1/4}).
\]
\begin{lemma}[Wall slope for divergence and strong sources]\label{rw09:slope}
Let $\Phi_a$ solve the auxiliary problem with a divergence source and wall data $\Phi_a(1)=W_a(1)=0$.
Let $I$ be a sufficiently narrow fixed wall collar, on which $\Phi_2$ and
$\theta$ vanish. Then
\begin{equation}\label{eic:trace}
 T_b|\Phi_a'(1)|\lesssim X_1+\nu(\|kW_a\|_s+
 \|\rho W_a'\|_{s,I})+\|\rho(F_1,F_2/k)\|_{s,I}.
\end{equation}
For an ordinary source $F_j$, $j=3,4$, the last term on the right-hand side can be
replaced by $C\min(b,\Gamma)\|F_j\|_{2,I}$.
\end{lemma}
\begin{proof}
\emph{Step 1. The slope as a moment.} Let $h_*$ be the solution of $Th_*=0$ with $h_*(1)=1$ which is regular at the axis, and let
$dm_*=w_*\,dr$ with $w_*=p^2r/\kappa^2$. Since $T=w_*^{-1}(w_*\partial_r)'-k^2$ and $w_*(1)=1$, by Green's identity, we have
\[
 (W_a,h_*)_{m_*}
  =\big[w_*(\Phi_a'h_*-\Phi_a h_*')\big]_0^1
  =\Phi_a'(1).
\]
Here both regular solutions are $O(r^n)$ at the axis, and $\Phi_a(1)=0$.

\emph{Step 2. The harmonic function $h_*$.} Let $z=Lr$, $q=(n^2+z^2)^{1/2}$ and $v=zI_n'(z)/I_n(z)$. By the modified Bessel equation, we have
\[
 (zI_n')'=q^2I_n/z,\qquad
 h_*(r)=\frac{r I_n'(Lr)}{I_n'(L)},\qquad
 r\frac{h_*'}{h_*}=\frac{\kappa^2}{v(Lr)},\qquad zv'=q^2-v^2 .
\]
By the power series, whose coefficients are positive, we have $v\ge n$ and $v=n+z^2/(2n+2)+O(z^4)$ near zero. Since
\[
 zq'=z^2/q\ge q^2-q^2,\qquad
 z(q-1)'=z^2/q\le 2q-1=q^2-(q-1)^2,
\]
by comparison, we get $\max(n,q-1)\le v\le q$.
Therefore, on $I$, the derivatives of $h_*$ of order $j$ are bounded by $C_jp^j e^{-cp(1-r)}$, and
in the inner disk, $h_*(r)\le(2r)^nh_*(1/2)$ with $h_*(1/2)\le Ce^{-cp}$.
It follows that $\|r^s p^2h_*/\kappa^2\|_*\lesssim p^{-1/2}$, and by Step~1,
$\nu p^{3/2}|\Phi_a'(1)|\lesssim\nu\|kW_a\|_s$. This proves \eqref{eic:trace} if $p\sqrt{t_0}\ge1$.

\emph{Step 3. The case $p\sqrt{t_0}<1$.} In this case, $H\asymp\sqrt{t_0}$.
Let $\chi_I$ be a cutoff equal to one close to the wall and supported in $I$, and let $\chi_H=0$ for $1-r<H$ and $\chi_H=1$ for $1-r>2H$ with $|\chi_H'|\lesssim H^{-1}$. We decompose
\begin{align*}
 \Phi_a'(1)
  &=(W_a,(1-\chi_I)h_*)_{m_*}
    +(W_a,\chi_I(1-\chi_H)h_*)_{m_*}
    +(W_a,\chi_I\chi_Hh_*)_{m_*} .
\end{align*}
For the first integral, we use $\Phi_a(1)=0$ and that $(1-\chi_I)h_*$ vanishes near the wall. Integrating by parts, we get
\[
 (W_a,(1-\chi_I)h_*)_{m_*}
 =-(\Phi_1,2\chi_I'h_*'+(\chi_I''+b_T\chi_I')h_*)_{m_*},
 \qquad b_T=w_*'/w_* .
\]
Here we used $Th_*=0$ and that $\Phi_2$ vanishes on $I$. On the support of $\chi_I'$, we have $|h_*|+p^{-1}|h_*'|\lesssim e^{-cp}$, so that the first integral is bounded by $C e^{-c'p}\|D_k\Phi_1\|_*\le C X_1/T_b$, since $T_b/A\lesssim p^{3/4}+\sqrt{t_0}p^{3/2}$. For the second integral, let $\WallDistance=1-r$. By $W_a(1)=0$ and $\rho\ge m$ on the collar, we have
\[
 |W_a(1-\WallDistance)|\lesssim m^{-1}\sqrt{\WallDistance}\,\|\rho W_a'\|_{s,I},
 \qquad \int_0^{2H}\sqrt{\WallDistance}\,d\WallDistance\lesssim H^{3/2}.
\]
Since $w_*$ and $h_*$ are bounded on the collar, we get
\[
 |(W_a,\chi_I(1-\chi_H)h_*)_{m_*}|\lesssim H^{3/2}m^{-1}\|\rho W_a'\|_{s,I}.
\]
For the third integral, we take the inner product of the equation with
$g=\chi_I\chi_H h_*/\overline{il(\lambda-r^2)}$ in $dm_*$. Since $|\lambda-r^2|\gtrsim1$
and $|w_*'/w_*|\lesssim1$ on the collar,
we have
\[
 \|\rho^{-1}D_kg\|_{*,I}\lesssim L^{-1}(\sqrt p+m^{-1}H^{-1/2}),
 \qquad T_b\|\rho^{-1}D_kg\|_{*,I}\lesssim1.
\]
Indeed, with $\WallDistance=1-r$, the nonconstant part of $\rho^{-2}$ is at most
$\sqrt{t_0/p}(\WallDistance+\sqrt{t_0p})^{-2}$, and therefore
\[
 \int_I\rho^{-2}e^{-cp\WallDistance}\,dr
 \lesssim p^{-1}+\sqrt{t_0/p}\int_0^\infty(\WallDistance+\sqrt{t_0p})^{-2}\,d\WallDistance
 \lesssim p^{-1}.
\]
The term $m^{-1}H^{-1/2}$ comes from the derivative of $\chi_H$ on an interval of length $H$. We integrate $F_1'$ and $TU_a$ by parts once. On $I$, we have
$U_a-W_a=-2n^2\Phi_a'/(r\kappa^2)+2n\Phi_a/r^2$, and replacing $\Phi_a''$ by $T\Phi_a=W_a$, we get
$\|D_k(U_a-W_a)\|_{s,I}\lesssim\|W_a\|_{s,I}+p\|D_k\Phi_1\|_*$, where $\nu p/A\lesssim1$.
The curvature term is bounded by $C T_b p^{-3/2}\|D_k\Phi_1\|_*\le CX_1$. This proves \eqref{eic:trace}.

\emph{Step 4. The strong sources.} By Step~1, the term with the coefficient $\nu p^{3/2}$ is bounded as before. The additional
coefficient of $\|F_j\|_{2,I}$ is bounded by
\begin{equation}\label{eic:strongtrace}
 C\min(\sqrt{t_0}\,p^{1/4},t_0^{1/4}p^{-1/2})\lesssim\min(b,\Gamma).
\end{equation}
Here the first bound attains its maximum at $p=t_0^{-1/3}$, where it equals
$t_0^{5/12}\le b$. For $\Gamma$, we use $p\le K/R$ and $s=1/2$.
\end{proof}
\subsection{Normalization of the actual fourth-order wall response}
\begin{lemma}[Frozen wall lift]\label{rw09:frozen}
Fix $M_0\ge1$, and assume that $p\le2M_0t_0^{-1/2}$. There is a regular lift
$\Phi_0$, supported in $I$, with
\[
 \Phi_0(1)=0,\qquad T\Phi_0(1)=1,\qquad |\Phi_0'(1)|\ge c_{M_0}H .
\]
It satisfies the two estimates in \eqref{eic:approxwall}. If
$p\le P_*$ with $P_*$ fixed, then
$\mathcal P\Phi_0=E_{-1}+LH^2g$, where $E_{-1}$ is a divergence source supported in the collar with flux norm at most
$C_{P_*}LH^{5/2}$ and $\|g\|_{C^1(I)}\le C_{P_*}$.
\end{lemma}
\begin{proof}
\emph{Step 1. The lift.} Here we have $H\asymp_{M_0}\sqrt{t_0}$. Let $\WallDistance=1-r$, let
$\chi$ be a real cutoff supported in $I$ and equal to one near the wall, and let
$b_T=1/r-2L^2r/\kappa^2$. We define
\[
 \mu^2=p^2+il(\lambda-1)/\nu,\quad \Re\mu>0,\quad
 c_*=\bigl(\mu^2+b_T(1)\mu-p^2\bigr)^{-1},\quad
 \Phi_0=c_*\chi(e^{-\mu \WallDistance}-h_*).
\]
Let $u=\Re\mu>0$ and $v=\Im\mu$. Since $1-R^2\ge c_0$, we have
\[
 2u|v|=L(1-R^2)/\nu\asymp H^{-2},
 \qquad u^2+v^2=|\mu^2|\lesssim_{M_0}H^{-2}.
\]
Therefore, $u\asymp |v|\asymp H^{-1}$. In the denominator of $c_*$, we have
$|\mu^2-p^2|\asymp H^{-2}$ and $|b_T(1)\mu|\lesssim H^{-1}$.
Since $h_*(1)=1$ and $Th_*=0$, we get
\[
 \Phi_0(1)=0,\qquad
 T\Phi_0(1)=c_*\big(\mu^2+b_T(1)\mu-p^2\big)=1,\qquad
 |\Phi_0'(1)|\ge |c_*|\,|v|\gtrsim H .
\]
The estimates below are uniform for fixed $M_0$. We write
$T\Phi_0=\chi B(r)e^{-\mu \WallDistance}+e$ with $B=c_*(\mu^2+b_T(r)\mu-k^2)$, where
the first two derivatives of $B$ are bounded. By the exponential decay away from the wall, the error
$e=c_*[T,\chi](e^{-\mu \WallDistance}-h_*)$ satisfies $p^j|\partial_r^k e|\le C_{jk}H^2$
for any fixed $j,k$. In particular, we have
\[
 \|D_k\Phi_0\|_*\lesssim H^{3/2},\quad \|T\Phi_0\|_s\lesssim H^{1/2},
 \quad\|(\rho\partial_r,k)T\Phi_0\|_s\lesssim mH^{-1/2} ,
\]
where we used $pH\lesssim m$, $\rho\le m+(p/t_0)^{1/4}\WallDistance$ for $m<1$, and
$A H^2/(\nu m)\lesssim t_0^{(1-s)/4}$.

\emph{Step 2. The residual.} We write
$T(\mathcal H_n-T)\Phi_0$ as a divergence. By the identity for $U_a-W_a$ in the proof of Lemma~\ref{rw09:slope}, its flux norm, multiplied by $\nu$, is at most $C\nu H^{1/2}$. Let $B_\chi=\chi B$. By $-\nu\mu^2+\nu p^2+il(\lambda-1)=0$, we have
\begin{align*}
 e^{\mu \WallDistance}(-\nu T+il(\lambda-r^2))(B_\chi e^{-\mu \WallDistance})
 &=\big[il(1-r^2)+\nu(k^2-p^2)-\nu b_T\mu\big]B_\chi\\
 &\quad-\nu(2\mu+b_T)B_\chi'-\nu B_\chi'' .
\end{align*}
On $I$, we have $|1-r^2|\le 2\WallDistance$, $|k^2-p^2|=n^2|r^{-2}-1|\lesssim p^2 \WallDistance$, $\nu p^2\lesssim L$ and $|\partial_r^jB_\chi|\lesssim1$ for $j\le2$. Therefore, the residual $E=(-\nu T+il(\lambda-r^2))(B_\chi e^{-\mu \WallDistance})$ satisfies
\[
 |E(1-\WallDistance)|\lesssim L(H+\WallDistance)e^{-c\WallDistance/H},\qquad
 \left|\int_{\WallDistance}^{|I|}E(1-y)\,dy\right|
 \lesssim LH^2 e^{-c'\WallDistance/H}.
\]
The last function has $L^2(I)$ norm $O(LH^{5/2})$, and the terms with derivatives of the cutoff and the curvature term are $O(LH^2)$ in $L^2$. All terms are supported in $I$, and we obtain
\begin{equation}\label{eic:approxwall}
 \mathcal X(\Phi_0)\lesssim\nu mH^{-1/2},\qquad
 \mathcal B(\mathcal P\Phi_0)\lesssim (p^{-3/4}+t_0^{1/4})\nu m H^{-1/2}.
\end{equation}
Here the norm of the residual is that of this explicit divergence form. If
$p\le P_*$, the exponential part of the curvature term has $L^2$ norm
$O_{P_*}(LH^{5/2})$. The harmonic part of the curvature term and the terms with derivatives of the cutoff, divided
by $LH^2$, are bounded in $C^1(I)$, uniformly
in $H$, which gives the function $g$.
\end{proof}

\begin{lemma}[Estimate for the normalized wall solution]\label{det:interiorunit}
For the parameters and wall collar of Lemma~\ref{rw09:frozen}, the normalized auxiliary problem $\mathcal P\Phi_b=0$, $\Phi_b(1)=0$, $T\Phi_b(1)=1$ has a unique regular solution. It satisfies \eqref{eic:wall}.
\end{lemma}
\begin{proof}
\emph{Step 1. The lift.} Let $\WallDistance=1-r$ and $\psi=\WallDistance^2\chi_0(\WallDistance/H)/2$, where $\chi_0=1$ near zero. Then
\[
 \psi(1)=\psi'(1)=0,\qquad T\psi(1)=1,\qquad
 |\partial_r^j\psi|\lesssim H^{2-j}\mathbf1_{\WallDistance<CH}\quad(0\le j\le4).
\]
Since $pH\le1$ and $L+\nu p^2\asymp\nu/H^2$, the residual $e=\mathcal P\psi$ is bounded by $C\nu H^{-2}\mathbf1_{\WallDistance<CH}$. On this collar, we have $\rho\lesssim m$, and therefore $Q(r)=\int_0^r e(t)dt$ satisfies
\[
 |Q|\lesssim\nu H^{-1}\mathbf1_{\WallDistance<CH},\qquad
 \|\rho Q\|_s\lesssim\nu m H^{-1/2}.
\]

\emph{Step 2. The solution.} By Lemma~\ref{rw07:collar}, there is a solution of $\mathcal P\phi=e$ with homogeneous auxiliary boundary conditions, whose norm, with $\Phi_2=0$, is at most $C\nu m H^{-1/2}$. Then $\Phi_b=\psi-\phi$ has the required wall values, and it is unique, since the auxiliary problem is invertible. For the explicit lift, we have
\begin{align*}
 A\|D_k\psi\|_*&\lesssim A H^{3/2}\lesssim\nu m H^{-1/2},\\
 \nu\|(\rho\partial_r,k)T\psi\|_s
   &\lesssim\nu (mH^{-1}+p)\sqrt H\lesssim\nu mH^{-1/2},
\end{align*}
where we used $A\lesssim (L+\nu p^2)m$. Finally, we have $pH\le1$ if $m=1$, and
$pH\le p\sqrt{t_0}\le\sqrt{t_0}p^{3/2}=m^2$ if $m<1$, since $p\ge1$. Therefore, $\nu\sqrt p\le\nu mH^{-1/2}$.
\end{proof}

\begin{lemma}[Normalized homogeneous response]\label{rw09:wall}
Under the assumptions of Lemma~\ref{rw09:frozen}, assume also that $t_0$ is sufficiently small. Then the equation $\mathcal P\Phi_b=0$ has a regular solution with
$\Phi_b(1)=0$, $T\Phi_b(1)=1$ and $|\Phi_b'(1)|\ge c H$.
This solution also satisfies the bound without decomposition
\begin{equation}\label{eic:wall}
 A\|D_k\Phi_b\|_*+\nu\|(\rho\partial_r,k)T\Phi_b\|_s
 +\nu\sqrt p\lesssim\nu mH^{-1/2} .
\end{equation}
\end{lemma}
\begin{proof}
\emph{Step 1. The case $p\ge P_*$.} We correct the lift of Lemma~\ref{rw09:frozen} by the full auxiliary
inverse \eqref{engin:mixed}. By Lemma~\ref{rw09:slope}, we have
\[
 |\Phi_b'(1)-\Phi_0'(1)|
 \lesssim T_b^{-1}(p^{-3/4}+t_0^{1/4})\nu mH^{-1/2}
 =(p^{-3/4}+t_0^{1/4})O(H).
\]
Taking $P_*$ large and then $t_0$ small, we get an error of at most $cH/2$
for $p\ge P_*$.

\emph{Step 2. The case $p\le P_*$.} We use the decomposition in
Lemma~\ref{rw09:frozen}. Here $m\asymp_{P_*}H^{1/2}$ and $T_b\asymp_{P_*}LH$,
so that the slope due to $E_{-1}$ is $O_{P_*}(H^{3/2})$.
For the remaining correction, let
$\mathcal P\Psi/L=Hg$ with zero auxiliary data. Its contribution to the
slope is $H|\Psi'(1)|$. By the auxiliary estimate, $\|T\Psi\|_*\lesssim H^{-1}$ and $\|D_k\Psi\|_{*,I}\lesssim R^s$.
On nested fixed wall collars $I'\subset I$, we claim that
\[
 \|T\Psi\|_{*,I'}\lesssim H\|T\Psi\|_{*,I}+\|D_k\Psi\|_{*,I}+H\|g\|_{*,I}.
\]
Indeed, let $W=T\Psi$, $B=(\mathcal H_n-T)\Psi$ and $\sigma=\operatorname{sgn}l$. Then
\[
 (-t_0 T+i\sigma(\lambda-r^2))W=Hg+t_0TB-4i\sigma n^2\Psi/\kappa^2,
 \qquad W(1)=0 .
\]
Let $\eta$ be a cutoff supported in $I$ with $\eta=1$ on $I'$. We take the inner product with $\eta^2 W$ in $dm_*$ and multiply by $e^{i\sigma\pi/4}$. On the collar, we have
\[
 \Re\big(e^{i\sigma\pi/4} i\sigma(\lambda-r^2)\big)
     =(r^2-R^2-\sigma\Im\lambda)/\sqrt2\ge c .
\]
By $2ab\le\epsilon a^2+\epsilon^{-1}b^2$ for the terms with derivatives of the cutoff and for the derivative of $B$, taking $\epsilon$ small, we obtain
\begin{align*}
 \|\eta W\|_*^2+t_0\|\eta D_kW\|_*^2
 &\lesssim t_0\|W\|_{*,I}^2+t_0\|D_k B\|_{*,I}^2
      +\|\Psi\|_{*,I}^2+H^2\|g\|_{*,I}^2,\\
 \|D_k B\|_{*,I}&\lesssim_{P_*}\|W\|_{*,I}+\|D_k\Psi\|_{*,I}.
\end{align*}
Here the second line follows from $B=-2n^2\Psi'/(r\kappa^2)+2n\Psi/r^2$ and $\Psi''=W-b_T\Psi'+k^2\Psi$, where all coefficients are bounded on the collar for $p\le P_*$. This proves the claim.
Applying it on nested fixed collars $I_2\subset I_1\subset I$ and using $H\asymp\sqrt{t_0}$, we get
\[
 \|W\|_{*,I_2}\lesssim H^2\|W\|_{*,I}+\|D_k\Psi\|_{*,I}
           +H\|g\|_{*,I}\lesssim H+R^s .
\]
By the one-dimensional trace inequality for $\Psi'$ on $I_2$ and $T\Psi=W$, we obtain
\[
|\Psi'(1)|\lesssim\|D_k\Psi\|_{*,I_2}+\|W\|_{*,I_2}\lesssim H+R^s .
\]
Taking $R_*>0$ small enough, we get the required relative error of the slope for $R\le R_*$.

\emph{Step 3. The case $p\le P_*$, $R\ge R_*$.} We subtract $g(1)\chi_\varepsilon$ from $g$, where $\chi_\varepsilon$ is supported in a collar of fixed width $\varepsilon$.
After normalization, the contribution of $g(1)\chi_\varepsilon$ to \eqref{eic:trace} is bounded by
$C_{P_*}\sqrt\varepsilon$. The remaining source vanishes at the wall and has a bounded
$H^1_k$ norm for fixed $\varepsilon$. By the estimate $K e(\phi)\lesssim G_0(f)$
of Proposition~\ref{rw07:ordinary} and
$R\ge R_*$, we get $\|D_k\Psi\|_*\lesssim_{P_*,R_*,\varepsilon}H$.
Using the two collars again, we see that the resulting slope tends to zero as $H\to0$. We choose
$R_*$, then $\varepsilon$, then $t_0$ in this order. Multiplying $\Psi$
by $H$, we obtain the lower bound also for $p\le P_*$.
Since $\Phi_b$ is the unique solution in Lemma~\ref{det:interiorunit}, the upper bound follows from that lemma.
\end{proof}

\begin{lemma}[Direct high-frequency clamped estimate]\label{rw09:largep}
Fix $M_0$ sufficiently large. If $p>2M_0t_0^{-1/2}$, then the clamped problem
in Proposition~\ref{rw09:clamped} is invertible and satisfies
\eqref{eic:poloidal} with $\Phi_2=0$ for all three classes of data.
\end{lemma}
\begin{proof}
\emph{Step 1. The test function.} Since $L\sqrt{t_0}=\sqrt{\nu L}\ll1$, we have
$n\ge M_0t_0^{-1/2}$ and $p\asymp n$. In this range, $\rho=1$, and $M$ is uniformly equivalent to the identity, since
$Kd\gtrsim n t_0^{1/3}\ge1$. Let $\omega=p^{-2}\kappa^2r^{-2s}$,
$a=W(1)$, $Z=W-ah_*$ and $D_*=\|D_kZ\|_s$. In the clamped problem, $W(1)=\Phi''(1)$ is free, and the inner product of $TU$ with $W$ in $dm_*$ would contain the boundary term $U'(1)\overline{W(1)}$. We remove it by using the moment of $W$. By $\Phi(1)=\Phi'(1)=0$, we have $(W,h_*)_{m_*}=0$, and therefore
$a=-(Z,h_*)_{m_*}/\|h_*\|_{m_*}^2$. We use the function
$Q=\omega W-ah_*=\omega Z+a(\omega-1)h_*$, which vanishes at the wall, and the norm
$\|v\|_-^2=\int |v|^2\omega^{-1}dm_*$. By the formula for $h_*'/h_*$, we have $r^{Cn}\le h_*\le r^n$ and $|h_*'|\le Cnh_*/r$.
In particular, $\|h_*\|_{m_*}\asymp\|h_*\|_-\asymp n^{-1/2}$,
$\|D_k h_*\|_s\lesssim\sqrt n$ and $\|D_k[(\omega-1)h_*]\|_-\lesssim n^{-1/2}$.
Indeed, we have $|\omega-1|\lesssim(1-r)r^{-2s-1}$,
$|\omega'|\lesssim r^{-2s-1}$, $dm_*\asymp r\,dr$ and $\omega^{-1}\lesssim r^{2s}$, since $p\asymp\kappa\asymp n$, and therefore
\[
 \|D_k[(\omega-1)h_*]\|_-^2
   \lesssim\int_0^1 r^{2n-2s-3}\big(1+n^2(1-r)^2\big)\,dr
   \lesssim n^{-1}.
\]
Here we used $\int_0^1r^a(1-r)^2dr=2/[(a+1)(a+2)(a+3)]$ with $a=2n-2s-3$ and $n$ large.

\emph{Step 2. Coercivity.} We claim that
\begin{align*}
 |a|&\lesssim \sqrt n\,\|Z\|_s,&
 \|D_kW\|_s+\|D_kQ\|_-&\lesssim D_*,\\
 \|W\|_s+\|Q\|_-&\lesssim n^{-1}D_*,
 &-\Re(TW,Q)_{m_*}&\ge (1-C/n)D_*^2 .
\end{align*}
The first three bounds follow from the formula for $a$ and the bounds for $h_*$. For the last inequality, let $\mathfrak a_m(f,g)=\int(f'\bar g'+k^2 f\bar g)dm_*$. Since $TW=TZ$, $Q(1)=Z(1)=0$ and $\omega\,dm_*=r^{1-2s}dr$, we have
\[
 -\Re(TW,Q)_{m_*}=D_*^2+
      \Re\int\omega' Z'\bar Z\,dm_*
      +\Re\big[\bar a\,\mathfrak a_m(Z,(\omega-1)h_*)\big].
\]
By $|a|\lesssim\sqrt n\|Z\|_s\lesssim n^{-1/2}D_*$, we get
\begin{align*}
 \left|\int\omega' Z'\bar Z\,dm_*\right|
 &\le \| (\log\omega)'/k\|_\infty\|Z'\|_s\|kZ\|_s\lesssim n^{-1}D_*^2,\\
 |a|\,|\mathfrak a_m(Z,(\omega-1)h_*)|
 &\le |a|D_*\|D_k[(\omega-1)h_*]\|_-\lesssim n^{-1}D_*^2 ,
\end{align*}
where we used $r(\log\omega)'=2L^2r^2/\kappa^2-2s$ and $rk\ge n$. This proves the claim.
By \eqref{engrec:B}, we also have
\[
 \|D_k(U-W)\|_s\lesssim\|W/r\|_s\lesssim D_*/n .
\]

\emph{Step 3. The bound for $\Phi$.} Since $\Phi(1)=0$, integrating by parts in $T\Phi=W$, we get
\begin{align*}
 (1-C/n)\|D_k\Phi\|_s^2
  &\le -\Re(T\Phi,\omega\Phi)_{m_*}
    \le\|W\|_s\|\Phi\|_s,\\
 \|\Phi\|_s&\le n^{-1}\|D_k\Phi\|_s\lesssim n^{-2}\|W\|_s .
\end{align*}
In the first line, the cross term is bounded by
$\|(\log\omega)'/k\|_\infty\|\Phi'\|_s\|k\Phi\|_s$.

\emph{Step 4. The energy estimate.} The viscous error and the other two terms satisfy
\begin{align*}
 |(T(U-W),Q)_{m_*}|
   &\le\|D_k(U-W)\|_s\|D_k Q\|_-\lesssim D_*^2/n,\\
 |(il(\lambda-r^2)W+4iln^2\Phi/\kappa^2,Q)_{m_*}|
   &\lesssim L(\|W\|_s+\|\Phi\|_s)\|Q\|_-
     \lesssim L D_*^2/n^2 .
\end{align*}
Here $|\lambda-r^2|\lesssim1$ in the interior range.
For $b_T=w_*'/w_*=(2n^2/\kappa^2-1)/r$, we have $|b_T|\le k$, and by
$Q(1)=0$, we get
\[
 (F_1'+F_2,Q)_{m_*}
 =-(F_1,Q'+b_TQ)_{m_*}+(F_2/k,kQ)_{m_*}.
\]
Taking the real part of the inner product of the clamped equation with $Q$, we obtain
\[
 \big[\nu(1-C/n)-CL/n^2\big]D_*^2
 \le C\|(F_1,F_2/k)\|_sD_* .
\]
By $n\ge M_0t_0^{-1/2}$, we have $L/n^2\le\nu/M_0^2$.
Taking $M_0$ large enough and using $|a|\lesssim n^{-1/2}D_*$ and $p\asymp n$, we get
$\nu(D_*+\sqrt p\,|a|)\lesssim\mathcal B(F_1,F_2/k)$.
We also have $A\|D_k\Phi\|_*\lesssim (A/n^2)\|kW\|_s$
with $A/(\nu n^2)\lesssim R^{-s}t_0^{-1/2}n^{-3/2}
\lesssim t_0^{(1-s)/4}$. This proves \eqref{eic:poloidal} for divergence data with $\Phi_2=0$.
For the two strong sources, we use $\|F_4/k\|_s\le p^{-1}\|F_4\|_s
\le Cb\|F_4\|_s$ and $\|F_3/k\|_s\le p^{-1}\|F_3/r\|_*
\le C\Gamma\|\kappa^{-1}D_k F_3\|_*$. This argument requires no lower bound for the
homogeneous slope for large $p$.

\emph{Step 5. Existence and uniqueness.} Let $\Phi_D$ be the solution of the auxiliary problem given by Proposition~\ref{rw07:mixed}, and let $\Phi_b$ be the solution of the homogeneous equation with $T\Phi_b(1)=1$ and $\Phi_b(1)=0$, obtained by subtracting from a smooth wall lift the auxiliary solution for its residual. If $\Phi_b'(1)=0$, then by Step~4, $D_*=0$, and by the formula for $a$, $T\Phi_b(1)=a=0$, which is a contradiction. Therefore, $\Phi_b'(1)\ne0$, and $\Phi_D-[\Phi_D'(1)/\Phi_b'(1)]\Phi_b$ solves the clamped equation. The uniqueness follows from the energy estimate.
\end{proof}
\subsection{Strong sources with arbitrary wall values}
\begin{lemma}[Auxiliary solutions for strong sources]\label{rw09:strong}
Suppose that $p\le 2M_0t_0^{-1/2}$. The auxiliary solution for $F_3+F_4$ satisfies, with
$\Phi_2=0$,
\[
 A\|D_k\Phi_a\|_*+\nu\|D_kW_a\|_s
 \lesssim\Gamma\|\kappa^{-1}D_kF_3\|_*+b\|F_4\|_s .
\]
Both sources may have a nonzero wall trace.
\end{lemma}
\begin{proof}
\emph{Step 1. The bound for $w_a$.} For $F_4\in L_s^2$, we first solve $(-\nu T+il(\lambda-r^2))w_a=F_4$ and
$T\phi_a=w_a$ with Dirichlet conditions for both. Let $D_0=Rb$, $Q=R^2-r^2$,
$J_0=(D_0^2+Q^2)^{1/2}$ and $\mu_0=LD_0=\nu/b^2$.
The scalar version of \eqref{engin:weakmass} applies since
$|s-L^2r^2/\kappa^2|/\kappa\le 1/2$ for $s=1/2$.
Thus $\mu_0\|w_a\|_s+
\sqrt{\nu\mu_0}\|D_kw_a\|_s\lesssim\|F_4\|_s$. We claim that
\[
 L\|(D_0+|Q|)w_a\|_s\lesssim\|F_4\|_s .
\]
Put $G=\|F_4\|_s$, $E_J=\|\sqrt{J_0}D_kw_a\|_s$ and
$\beta=(\log(r^{-s}\kappa))'$. For $B=J_0,Q$, we have
\[
 (-Tw_a,Bw_a)_s=\int_0^1
 \left[B(|w_a'|^2+k^2|w_a|^2)
 +(B'+2B\beta)w_a'\overline{w_a}\right]r^{1-2s}\,dr .
\]
Since $D_0=Rb\le R^2$ and $\nu=LRb^3$, we get
\[
 \frac{|Q'|^2+|J_0'|^2}{J_0}\lesssim1+R^2/D_0,\qquad
 \nu(1+R^2/D_0)\lesssim LD_0^2,\qquad
 |\beta|\le k/2 .
\]
Consequently the term with $B'$ is bounded, after multiplication by
$\nu$, by $\eta\nu E_J^2+C_\eta G^2/L$ for any $\eta>0$.
The term with $2J_0\beta$ costs at most $\nu E_J^2/2$.
As $|l\Im\lambda|\le\epsilon\sqrt{\nu L}\le\epsilon LD_0$,
the real part with $J_0w_a$ and the imaginary part with $Qw_a$ give
\begin{align*}
 \nu E_J^2&\lesssim G\|J_0w_a\|_s+G^2/L,\\
 L\|Qw_a\|_s^2&\lesssim G\|J_0w_a\|_s+\nu E_J^2+G^2/L .
\end{align*}
Now use $\|J_0w_a\|_s^2=D_0^2\|w_a\|_s^2+\|Qw_a\|_s^2$
and $LD_0\|w_a\|_s\lesssim G$.

\emph{Step 2. The bound for $\phi_a$.} Let $v$ be a regular function with $v(1)=0$ and $\|D_kv\|_*=1$.
Integrating $(|v|^2)'$ from each endpoint, we get
\begin{align*}
 |v(r)|^2
 &\le2\|v'\|_{*,(0,r)}\|v/r\|_{*,(0,r)}
     \le 2/n,\\
 |v(r)|^2
 &\le(2/r)\|v'\|_{*,(r,1)}\|v\|_{*,(r,1)}
     \le 2/(Lr).
\end{align*}
Therefore, $|v(r)|^2\lesssim\kappa(r)^{-1}$. By the Cauchy--Schwarz inequality in
$r\,dr$ and Step~1, we have
\[
 |(w_a,v)_*|
 \lesssim \frac{\|F_4\|_s}{L}
 \left(\int_0^1\frac{r^{2s+1}\,dr}
                  {\kappa(r)(D_0+|Q|)^2}\right)^{1/2}.
\]
By the elliptic coercivity, $\|D_k\phi_a\|_*$ is bounded by the supremum of $|(w_a,v)_*|$
over these $v$. With $y=r^2$, it remains to prove that
\[
 \int_0^1\frac{y^s\,dy}{(n^2+L^2y)^{1/2}(D_0+|R^2-y|)^2}
 \lesssim_s \frac{R^{2s}}{K D_0}.
\]
Let $y_0=R^2$, and split the integral at $y_0/2$ and $2y_0$, where each interval is intersected with $(0,1)$. Since $D_0\le y_0$, $\kappa(\sqrt y)\ge K\sqrt{y/y_0}$ for $y<y_0$ and $\kappa(\sqrt y)\ge K$ for $y\ge y_0$, we have
\begin{align*}
 I_{\rm in}&\lesssim\frac{\sqrt {y_0}}{K y_0^2}\int_0^{y_0/2}y^{s-1/2}\,dy
             \lesssim K^{-1}y_0^{s-1},\\
 I_{\rm crit}&\lesssim\frac{y_0^s}{K}\int_{\mathbb R}(D_0+|u|)^{-2}\,du
             =\frac{2y_0^s}{KD_0},\\
 I_{\rm out}&\lesssim K^{-1}\int_{2y_0}^{\infty}y^{s-2}\,dy
             \lesssim_s K^{-1}y_0^{s-1}.
\end{align*}
Since $A R^s/(L\sqrt{K D_0})=\sqrt{t_0/D_0}=b$ and $\sqrt{\nu/\mu_0}=b$, we obtain
$A\|D_k\phi_a\|_*+\nu\|D_kw_a\|_s\lesssim b\|F_4\|_s$.
We correct $\nu T(\mathcal H_n-T)\phi_a$ as an ordinary divergence source by
\eqref{engrec:B}, and $-4il n^2\phi_a/\kappa^2$ as a differentiable source with zero wall value
by \eqref{engin:ordinary}. Both corrections are bounded by $Cb\|F_4\|_s$.

\emph{Step 3. The source $F_3$.} We split $F_3$ by a fixed wall cutoff. The part away from the wall has zero trace, and we apply \eqref{engin:ordinary}. For the part
$F_w$ near the wall, we solve the Dirichlet second-order equation for $w$ on a slightly wider fixed
collar. With $S=L+\nu p^2$, taking the real part after multiplication by a constant phase, we get
$S\|w\|_2+\sqrt{\nu S}\|D_kw\|_2\lesssim\|F_w\|_2$.
Let $T\phi_a=\chi w$, where $\chi$ is a cutoff vanishing near the inner edge. By the elliptic
duality on the collar, we have $\|D_k\phi_a\|_*\lesssim\|F_w\|_2/(pS)$ and
$\nu\|D_k(\chi w)\|_s\lesssim H\|F_w\|_2$, and the derivatives of $\chi$ give a flux of norm at most $C\nu\|w\|_2$. Since $k/\kappa=1/r\asymp1$ on the collar, $A/(pS)\le\Gamma$ and
$H\lesssim\sqrt{t_0}\le\Gamma$, the sum of these terms is bounded by $C\Gamma\|\kappa^{-1}D_kF_3\|_*$. We correct the viscous difference and the
curvature as for $F_4$.
\end{proof}

\begin{proof}[Proof of Proposition~\ref{rw09:clamped}]
If $p>2M_0t_0^{-1/2}$, the estimate is Lemma~\ref{rw09:largep}. Let $p\le2M_0t_0^{-1/2}$, and
let $\Phi_a$ be the auxiliary solution of Proposition~\ref{rw07:mixed}
in the original variables for the rough flux and of Lemma~\ref{rw09:strong}
for the two strong forces. We set
\[
 \Phi=\Phi_a-\frac{\Phi_a'(1)}{\Phi_b'(1)}\Phi_b .
\]
Let $c_a=-\Phi_a'(1)/\Phi_b'(1)$. By Lemma~\ref{rw09:wall}, we have
\[
 \Phi(1)=\Phi'(1)=0,\qquad W(1)=c_a,\qquad |c_a|\le C H^{-1}|\Phi_a'(1)|.
\]
Keeping the function $\Phi_2$ of $\Phi_a$ in the decomposition of $\Phi$, we obtain
\begin{align*}
 \mathcal X(\Phi)+\nu\sqrt p\,|W(1)|
 &\le \mathcal X(\Phi_a)+|c_a|\big(\mathcal X(\Phi_b)+\nu\sqrt p\big)\\
 &\le \mathcal X(\Phi_a)+C\nu mH^{-3/2}|\Phi_a'(1)|.
\end{align*}
By Lemma~\ref{rw09:slope}, the last term is bounded by the right-hand side of \eqref{eic:poloidal}. For zero data, the auxiliary solution is zero, and $c_a=0$ by $|\Phi_b'(1)|\ge cH$, which gives the uniqueness.
\end{proof}
\subsection{The spin estimate with a thin critical circle at bounded critical frequency}\label{eic:q42}
\begin{proposition}[Spin estimate at bounded critical frequency]\label{rw09:thinspin}
Fix $s=1/2$. Suppose that $K\le M_1$ with $M_1$ fixed, and let $f$ be the solution of
$(-\nu\Delta_{n+1,l}+il(\lambda-r^2))f=F$ with $f(1)=0$ which is regular at the
axis. If $d$ is sufficiently small depending on $M_1$ and $c_0$, then
\begin{equation}\label{eic:thinspin}
 R^s\|\kappa k(\rho(1-\theta)f',kf)\|_s+
 \|\theta\kappa k f'\|_M\lesssim_{M_1,c_0} \frac{K}{LRb}\|k D_kF\|_* .
\end{equation}
\end{proposition}
Let $\ScaledRadius=r/R$, $S=1/R$, $m_+=n+1$, $J=LR$, $k_{\ScaledRadius}=(n^2/\ScaledRadius^2+J^2)^{1/2}$,
$u(\ScaledRadius)=f(R\ScaledRadius)$, $H_{\ScaledRadius}=F(R\ScaledRadius)/(LR^2)$ and $G_{\ScaledRadius}=\|k_{\ScaledRadius}(\partial_{\ScaledRadius},k_{\ScaledRadius})H_{\ScaledRadius}\|_{\ScaledRadius d\ScaledRadius}$.
Then $\|kD_kF\|_*=LRG_{\ScaledRadius}$, and the operator is
$P=-t\Delta_{m_+,J}+i\operatorname{sgn}(l)(1-\ScaledRadius^2)-\zeta$ with
$|\zeta|\le\epsilon\sqrt t$ and $t=d^3$. It suffices to bound the
two norms on the left-hand side of \eqref{eic:thinspin}, in the variable $\ScaledRadius$, by $C_{M_1}d^{-1}G_{\ScaledRadius}$.
Indeed $k=R^{-1}k_{\ScaledRadius}$ and $f'=R^{-1}u'$, while both
$R^s\|\cdot\|_s$ and $\|\cdot\|_M$ supply one factor $R$.
The right-hand side is $K G_{\ScaledRadius}/(Rd)$.
\begin{lemma}[Global mass and fixed transition collars]\label{rw09:spinlocal}
With $P,u,H_{\ScaledRadius},G_{\ScaledRadius}$ and $S$ as above, let $w=(1+\ScaledRadius^2)^{-1}$. Then
\[
 d\|wu\|_*+\sqrt{td}\|(wu)'\|_*\lesssim G_{\ScaledRadius} .
\]
On any fixed interval separated from the axis, the critical circle and the outer
endpoint, we have $\|u\|_*+\|u'\|_*+t\|u''\|_*\lesssim G_{\ScaledRadius}$, where
the constant is uniform in $S$.
\end{lemma}
\begin{proof}
\emph{Step 1. The global bound.} In this subsection, $\|\cdot\|_*$ is taken with the measure $\ScaledRadius\,d\ScaledRadius$. Let $a=wu$.
Conjugating the second-order operator with $w$, we get the real form
\[
\|a'\|_*^2+\int (m_+^2/\ScaledRadius^2+J^2-|w'/w|^2)|a|^2 \ScaledRadius d\ScaledRadius\ge\|a'\|_*^2 ,
\]
since $|w'/w|\le2/\ScaledRadius$ and $m_+\ge2$.
Taking the real part of the equation and the imaginary part after multiplication by a smooth sign of
$1-\ScaledRadius^2$ which changes across $|\ScaledRadius-1|<d$, we obtain
\[
 d\|wu\|_*+\sqrt{td}\|(wu)'\|_*\lesssim\|wH_{\ScaledRadius}\|_*\le G_{\ScaledRadius}.
\]
Indeed, outside the critical band, we have $|1-\ScaledRadius^2|\gtrsim d$, and the mass in the band is
bounded by the mass on a neighboring band and $Cd^2\|(wu)'\|_*^2$.
The derivative of the sign function gives an error of order $O((t/d)\|(wu)'\|_*\|wu\|_*)$,
$|w'/w|\le1$, and the real spectral shift satisfies $|\zeta|/d\ll1$.

\emph{Step 2. The fixed intervals.} On fixed intervals separated from zero, one and the outer endpoint,
we take the inner product with $u$ times a squared cutoff and multiply by a constant phase. Since the terms with derivatives of the cutoff are bounded by $\sqrt t\|u\|_*$ on a wider interval and $\sqrt t/d\le1$, we get
$\|u\|_*+\sqrt t\|u'\|_*\lesssim G_{\ScaledRadius}$. By
the equation, $t\|u''\|_*\lesssim G_{\ScaledRadius}$. Differentiating gives
\[
 (P+t/\ScaledRadius^2)u'=H_{\ScaledRadius}'
   +\big(2tm_+^2/\ScaledRadius^3+2i\operatorname{sgn}(l)\ScaledRadius\big)u .
\]
The added potential $t/\ScaledRadius^2$ is nonnegative. The right-hand side has norm $O(G_{\ScaledRadius})$ on the fixed interval, and
applying the same estimate to $u'$ on a narrower interval, we obtain
$\|u'\|_*\lesssim G_{\ScaledRadius}$.
In particular, for each fixed cutoff $\xi$ of a partition with derivatives supported in
these intervals, $\|k_{\ScaledRadius}(\partial_{\ScaledRadius},k_{\ScaledRadius})[P,\xi]u\|_*\lesssim G_{\ScaledRadius}$.
The constants are independent of $S$ as $S\to\infty$.
\end{proof}

\begin{lemma}[Critical spin patch]\label{rw09:criticalspin}
Under the assumptions of Proposition~\ref{rw09:thinspin}, for a fixed smooth
cutoff $\xi$ supported sufficiently close to $\ScaledRadius=1$, we have
\[
 K\|\xi u\|_{L^2(d\ScaledRadius)}
   +\|M\partial_y(\xi u)\|_{L^2(dy)}
 \lesssim_{M_1,c_0}d^{-1}G_{\ScaledRadius},\qquad y=\ScaledRadius^2-1 .
\]
\end{lemma}
\begin{proof}
\emph{Step 1. The model operator.} On the critical patch, let $\CriticalCoordinate=(\ScaledRadius^2-1)/d$ and $\beta=dK$. By conjugation, we may assume
$l>0$. The norm $\|\cdot\|_B$ with the weight
$B(v)=\beta+(-v)_++\beta v_+$ in the Fourier variable is equivalent to
$\beta\|g\|_2+\|m_\beta(D_{\CriticalCoordinate})g'\|_2$, where
$m_\beta(v)=\beta/(\beta^2+\min(1,v_+)^2)^{1/2}$.
The inverse of $P_0=-4\partial_{\CriticalCoordinate}^2+c-i\CriticalCoordinate$ with $\Re c\ge-C$ has the kernel
\[
 \mathbf1_{z\le v}\exp[-4(v^3-z^3)/3-c(v-z)].
\]
For $z\le v$, we have $B(v)\le(1+v-z)B(z)$. With
$I=\int_z^v y^2dy\ge(v-z)^3/12$, both Schur integrals of
$(1+(v-z)^a)e^{-2I}(1+z^2)$ are bounded for any fixed $a$. Indeed, in one direction, we integrate
$z^2 e^{-I}=\partial_z e^{-I}$, and in the other direction, we use
$z^2\le 2v^2+2(v-z)^2$. Therefore, $P_0^{-1}\partial_{\CriticalCoordinate}^j$ is uniformly
bounded in this norm for $0\le j\le2$, and
$\|P_0^{-1}h\|_B\lesssim\|(\partial_{\CriticalCoordinate},\beta)h\|_2$.
For a frequency shift by $v_0$, we split at $|z|=2|v_0|$. For $|z|\ge2|v_0|$, we have
$B(z+v_0)\le 2B(z)$ and $|z|\le2|z+v_0|$, and for $|z|<2|v_0|$, the ratio is
$O(1+|v_0|/\beta)$. Therefore,
\[
 \|P_0^{-1}e^{iv_0\CriticalCoordinate}\partial_{\CriticalCoordinate}^j g\|_B
 \lesssim(1+|v_0|^j+|v_0|^{j+1}/\beta)\|g\|_B.
\]

\emph{Step 2. The normalized operator.} The normalized operator is
$-4(1+d\CriticalCoordinate)\partial_{\CriticalCoordinate}^2-4d\partial_{\CriticalCoordinate}+
[m_+^2d^2/(1+d\CriticalCoordinate)+J^2d^2-\zeta/d-i\CriticalCoordinate]$.
We cut off $d\CriticalCoordinate$ at $|d\CriticalCoordinate|<c_1$ and freeze the constant term at zero.
The $j$th absolute moment of the Fourier transform of $d\CriticalCoordinate\psi(d\CriticalCoordinate/c_1)$ is
$O_j(c_1(d/c_1)^j)$. By the estimate for the frequency shift, the error in the principal coefficient
has operator norm $O(c_1+d^2/c_1+d^3/(\beta c_1^2))$. The first-order term has operator norm $O(d)$, and the variation of the coefficient of order zero has norm
$O_{c_1}(\beta^2(1+d/\beta))$. Taking $c_1$ small and then $d$ small, with $K\le M_1$, we get an invertible operator with the bounds of Step~1.

\emph{Step 3. Conclusion.} First take $\xi=1$ near $\ScaledRadius=1$, so that the derivatives of $\xi$ are supported on fixed intervals separated from the critical circle. We apply these bounds to $\xi u$
with the source $Q=\xi H_{\ScaledRadius}+[P,\xi]u$. With $y=\ScaledRadius^2-1$ as the variable of $Q$ and $\xi u$ on the patch and $g(\CriticalCoordinate)=(\xi u)(d\CriticalCoordinate)$, by $dy=d\,d\CriticalCoordinate$ and $\beta=dK$, we obtain
\begin{align*}
 \|(\partial_{\CriticalCoordinate},\beta)(Q(d\CriticalCoordinate)/d)\|_{L^2(d\CriticalCoordinate)}
   &=d^{-1/2}\|(\partial_y,K)Q\|_{L^2(dy)}
     \lesssim d^{-1/2}G_{\ScaledRadius},\\
 K\|\xi u\|_{L^2(dy)}+\|M\partial_y(\xi u)\|_{L^2(dy)}
   &= d^{-1/2}\big(\beta\|g\|_2+\|m_\beta(D_{\CriticalCoordinate})g'\|_2\big)
     \lesssim d^{-1}G_{\ScaledRadius} .
\end{align*}
Here we used Lemma~\ref{rw09:spinlocal} for $[P,\xi]u$, and $dy=2\ScaledRadius\,d\ScaledRadius$ with $\ScaledRadius\asymp1$ on the patch.
For an arbitrary cutoff in the lemma, first apply the estimate with a cutoff equal to one on its support and near the critical circle. Multiplication by the original cutoff is bounded in the $M$ norm, by $M(\eta)/M(\zeta)\le 1+|\eta-\zeta|/K$ and convolution. The term in which the derivative falls on this cutoff is controlled by the first term on the left.
\end{proof}

\begin{lemma}[Axis and exterior spin bounds]\label{rw09:spinends}
In the scaled variables of Proposition~\ref{rw09:thinspin}, let $\xi$ be a fixed
critical cutoff with $\xi=1$ near $\ScaledRadius=1$. For $s=1/2$ and $K\le M_1$, we have
\[
 \|\kappa k_{\ScaledRadius}(\partial_{\ScaledRadius},k_{\ScaledRadius})((1-\xi)u)\|_{L^2(d\ScaledRadius)}
 \lesssim_{M_1,c_0}d^{-1}G_{\ScaledRadius} .
\]
Here $H_{\ScaledRadius}(S)$ may be nonzero.
\end{lemma}
\begin{proof}
\emph{Step 1. Localization at the axis.} Let $\alpha$ be a cutoff with $\alpha=1$ on $0\le \ScaledRadius\le1/2$ and $\alpha=0$ for $\ScaledRadius\ge3/4$. The critical cutoff $\xi$ is supported near $\ScaledRadius=1$ and vanishes on $[0,3/4]$. Let $v=\alpha u$, $m=m_+$ and $\epsilon_l=\operatorname{sgn}l$. Then
\[
 G_v=Pv=\alpha H_{\ScaledRadius}-t\{2\alpha'u'+(\alpha''+\ScaledRadius^{-1}\alpha')u\}.
\]
The derivatives of $\alpha$ are supported on a fixed collar away from $0,1,S$, where $k_{\ScaledRadius}\asymp_{M_1}1$, and by Lemma~\ref{rw09:spinlocal}, $u$, $u'$ and $tu''$ are bounded in $L^2(\ScaledRadius\,d\ScaledRadius)$ on this collar. Therefore, $\|k_{\ScaledRadius}(\partial_{\ScaledRadius},k_{\ScaledRadius})G_v\|_*\lesssim G_{\ScaledRadius}$. The same lemma bounds $(1-\xi)u$ on the fixed transition intervals separated from the critical circle and the wall. Since $1-\ScaledRadius^2\ge7/16$ on $\operatorname{supp}v$, taking the imaginary part of $(Pv,v)_*$, we get $\|v\|_*\lesssim\|G_v\|_*\lesssim G_{\ScaledRadius}$ for $|\zeta|$ small.

\emph{Step 2. The derivative of $v$.} Let $h=(\partial_{\ScaledRadius}-m/\ScaledRadius)v$. By the identity $(\partial_{\ScaledRadius}-m/\ScaledRadius)\Delta_{m,J}=\Delta_{m+1,J}(\partial_{\ScaledRadius}-m/\ScaledRadius)$ and the derivative of the phase, we have
\[
 P_{m+1}h=(\partial_{\ScaledRadius}-m/\ScaledRadius)G_v+2i\epsilon_l \ScaledRadius v=:g_h ,
\]
where $P_{m+1}$ is $P$ with the angular order $m+1$. Since $1/\ScaledRadius\le k_{\ScaledRadius}$ and $m/\ScaledRadius^2\le2k_{\ScaledRadius}^2$, we get
\[
 \|g_h/\ScaledRadius\|_*\le \|k_{\ScaledRadius} G_v'\|_*+2\|k_{\ScaledRadius}^2G_v\|_*+2\|v\|_*\lesssim G_{\ScaledRadius}.
\]
For $w=h/\ScaledRadius$, let $M=\|w\|_*$ and
$E^2=\|w'\|_*^2+((m+1)^2-1)\|w/\ScaledRadius\|_*^2+J^2\|w\|_*^2$.
In the equation for $w$, the radial derivatives are $w''+3w'/\ScaledRadius$. Taking the inner product with $w$ in $L^2(\ScaledRadius\,d\ScaledRadius)$, we get
\[
 tE^2-2t\int w'\bar w\,d\ScaledRadius
 +i\epsilon_l\int(1-\ScaledRadius^2)|w|^2\ScaledRadius\,d\ScaledRadius-\zeta M^2=(g_h/\ScaledRadius,w)_* .
\]
Near zero, $v=\ScaledRadius^m a(\ScaledRadius^2)$ and $w=2\ScaledRadius^m a'(\ScaledRadius^2)$, so that the real part of the second term is zero. Its modulus is at most $2t\|w'\|_*\|w/\ScaledRadius\|_*\le CtE^2$. Taking the real part and the imaginary part with the sign $\epsilon_l$, we obtain
\[
 tE^2\le C G_{\ScaledRadius} M+|\zeta| M^2,\qquad
 (7/16)M^2\le C G_{\ScaledRadius} M+CtE^2+|\zeta|M^2 .
\]
For $|\zeta|$ sufficiently small, we get $M+\sqrt t\|w/\ScaledRadius\|_*\lesssim G_{\ScaledRadius}$.
Since $\|w\|_{L^2(d\ScaledRadius)}^2\le\|w\|_*\|w/\ScaledRadius\|_*$, we obtain
$\|h/\ScaledRadius\|_{L^2(d\ScaledRadius)}\lesssim t^{-1/4}G_{\ScaledRadius}$.
For $v_*=v/\ScaledRadius^2$, we have $h/\ScaledRadius=\ScaledRadius v_*'-(m_+-2)v_*$ and
$\Re\int \ScaledRadius v_*'\bar v_*\,d\ScaledRadius=-\|v_*\|_2^2/2$, and therefore
$\|v/\ScaledRadius^2\|_{L^2(d\ScaledRadius)}\le(m_+-3/2)^{-1}\|h/\ScaledRadius\|_{L^2(d\ScaledRadius)}$.
This also bounds $v'/\ScaledRadius$. For $s=1/2$, the density at the axis is
$d\ScaledRadius$, and $\kappa k_{\ScaledRadius}\asymp_{M_1}\ScaledRadius^{-1}$, which gives the bound near the axis.

\emph{Step 3. The exterior annuli.} For the dyadic annuli $\ScaledRadius\asymp A_0\ge2$, let $k_A=(n^2/A_0^2+J^2)^{1/2}$,
and let $G_A$ be the norm $G_{\ScaledRadius}$ on a fixed enlargement, where
$|1-\ScaledRadius^2|\gtrsim A_0^2$. Using nested cutoffs with derivatives of order $j$ of size
$O(A_0^{-j})$, we get
\[
 U(I):=\|u\|_{*,I}+(\sqrt t/A_0)\|u'\|_{*,I}
 \lesssim A_0^{-2} k_A^{-2}G_A+\sqrt t A_0^{-2}\|u\|_{*,I^+}.
\]
Applying this twice and using the global bound $\|u\|_{*,I^+}\lesssim A_0^2d^{-1}G_{\ScaledRadius}$, we obtain
$U(I)\lesssim A_0^{-2}(k_A^{-2}G_A+d^2G_{\ScaledRadius})$.
Away from the wall, we apply the same local estimate to the differentiated equation, whose
right-hand side is $H_{\ScaledRadius}'+O(A_0)u$, and the terms with derivatives of the cutoffs satisfy
$\sqrt t A_0^{-2}\|u'\|_{*,I^+}\lesssim A_0^{-1}U(I^+)$.
By $A_0 k_A\ge1$, we get
$\|u'\|_{*,I}\lesssim A_0^{-2}k_A^{-1}G_A+d^2 A_0^{-3}G_{\ScaledRadius}$.
In $\|\kappa k_{\ScaledRadius} D_{k,\ScaledRadius} u\|_{L^2(d\ScaledRadius)}$, the
coefficients are $O(A_0^{1/2}k_A^2)$ for $u'$ and $O(A_0^{1/2}k_A^3)$ for
$u$. Since $k_A\lesssim_{M_1}1$, their sum on each annulus is bounded by
$C_{M_1}A_0^{-3/2}(G_A+d^2G_{\ScaledRadius})$, and we can sum the squares.

\emph{Step 4. The last annulus.} On the last annulus $A_0\asymp S$, let $y=\sqrt \ScaledRadius\,u$. We reflect $y$ and
$\sqrt \ScaledRadius H_{\ScaledRadius}$ oddly across $S$, and reflect the potential
$Q=t((m_+^2-1/4)/\ScaledRadius^2+J^2)+i\operatorname{sgn}(l)(1-\ScaledRadius^2)-\zeta$ evenly.
If $S$ is bounded, we take a narrower collar separated from the critical ring.
In all cases, we have $|\Im Q|\gtrsim_{c_0} S^2$ and $|Q'|\lesssim_{M_1} S$.
The reflected equation has no point mass at $S$, while its derivative
has the point source $-2\sqrt S H_{\ScaledRadius}(S)\delta_S$. For a cutoff $\chi_*$,
the energy of $y'$ is
$t\|(\chi_*y')'\|_2^2+S^2\|\chi_*y'\|_2^2$, and the value of $\chi_*y'$ at $S$ is bounded
by $Ct^{-1/4}S^{-1/2}$ times its square root. Therefore, the point source adds
$Ct^{-1/4}S^{-1}|H_{\ScaledRadius}(S)|$ to the $L^2$ bound for $y'$.
The other sources and the terms with derivatives of the cutoffs satisfy the previous estimates,
since $\|Q'y\|_2\lesssim S\|u\|_*$ and
$\|(\sqrt \ScaledRadius H_{\ScaledRadius})'\|_2\lesssim\|H_{\ScaledRadius}'\|_*+S^{-1}\|H_{\ScaledRadius}\|_*$.
By the trace inequality on a collar of width $c/k_S$, we have
$|H_{\ScaledRadius}(S)|\lesssim S^{-1/2}k_S^{-3/2}G_S$.
Multiplying by $S^{1/2}k_S^2$, we bound the boundary term by
$Ct^{-1/4}S^{-1}k_S^{1/2}G_S\lesssim C_{M_1}d^{-1}G_S$.
Combining these bounds with Lemma~\ref{rw09:spinlocal} on the transition intervals, we complete the proof.
\end{proof}

\begin{remark}[Restriction on the radial weight]\label{note:axis-weight-limit}
If $s=1/2$ is replaced by any $2/3<s<1$ in \eqref{eic:thinspin}, the estimate is false with the stated power of the viscosity. To see this, fix $n=1$, $l=L>0$ and $0<R^2<1-c_0$, let $\lambda=R^2$, and fix $M_1\ge K$. With $\varepsilon=\sqrt\nu$ and a nonzero $\chi\in C_c^\infty((1,2))$, let
\[
 f_\nu(r)=\varepsilon^{1+s}\chi(r/\varepsilon),\qquad
 F_\nu=(-\nu\Delta_{2,L}+iL(R^2-r^2))f_\nu .
\]
These functions have zero wall trace and vanish near the axis for each sufficiently small $\nu$. For $y=r/\varepsilon$, we have
\[
 \varepsilon^{-1-s}F_\nu(\varepsilon y)
 =-\chi''-y^{-1}\chi'+4y^{-2}\chi+
   [\nu L^2+iL(R^2-\nu y^2)]\chi .
\]
The right-hand side is uniformly bounded in $C^1$. On this annulus, $\theta=0$, $\rho=1$, $\kappa\asymp1$ and $k\asymp\varepsilon^{-1}$. Therefore, the mass term on the left-hand side of \eqref{eic:thinspin} and the source norm satisfy
\begin{align*}
 R^s\|\kappa k^2 f_\nu\|_s&\gtrsim_R
  \varepsilon^{1+s-2}\varepsilon^{1-s}
    \|\chi\|_{L^2((1,2),y^{1-2s}dy)}\gtrsim_{R,\chi}1,\\
 \|kD_kF_\nu\|_*&\lesssim
  \varepsilon^{1+s-2}\varepsilon=\varepsilon^s .
\end{align*}
Since $Rb=(\nu R^2/L)^{1/3}$, the right-hand side of \eqref{eic:thinspin} is $O(\nu^{s/2-1/3})$, which tends to zero for $s>2/3$.
\end{remark}

\begin{proof}[Proof of Proposition~\ref{rw09:thinspin}]
We use Lemma~\ref{rw09:criticalspin} on the critical patch, where
$\kappa$ and $k_{\ScaledRadius}$ are comparable to $K\le M_1$, and
Lemma~\ref{rw09:spinends} on its complement, where $\rho\le1$.
On the overlaps of the cutoffs, the ordinary first derivative is bounded by
Lemma~\ref{rw09:spinlocal}. Returning to $r=R\ScaledRadius$ and using
$\|kD_kF\|_*=LRG_{\ScaledRadius}$, we obtain \eqref{eic:thinspin}.
\end{proof}
\subsection{Solving the coupled pressure equations}
Let $\pi$ denote the physical pressure minus the data pressure $p_F$,
and put $\alpha=n^2/\kappa^2$. Since $v_r=ia$ and $v_\theta=f-a$,
\[
 -ir(\Delta_l v)_r=r\Delta_{n,l}a-a/r-2n(f-a)/r=U-2nf/r .
\]
At the wall $\Phi=\Phi'=f=0$, so $U(1)=W(1)$. The pressure and the
spin of order $n+1$ satisfy
\begin{align*}
 \Delta_{n,l}\pi&=-4l\Phi,& \pi'(1)&=i\nu W(1),\\
 \big[-\nu\Delta_{n+1,l}+il(\lambda-r^2)\big]f
 &=H_F+iD_-\pi,& f(1)&=0 .
\end{align*}
Multiplying the radial equation by $-ir$ and applying $T$, we use
\begin{align*}
 T\big((\lambda-r^2)\Phi\big)&=(\lambda-r^2)W-4r\Phi'-4\alpha\Phi,\\
 T(r\pi')&=r(\Delta_{n,l}\pi)'+2\alpha\Delta_{n,l}\pi
          =-4l(r\Phi'+2\alpha\Phi).
\end{align*}
The terms containing $r\Phi'$ cancel. Since $T\Phi[F-\nabla_l p_F]=-g$,
the resulting equation is
\[
 \mathcal P\Phi=-g-2\nu nT(f/r).
\]
\begin{lemma}[Pressure with homogeneous Neumann data]\label{rw09:neumann}
Let $\Delta_{n,l}\pi_j=-4l\Phi_j$, $\pi_j'(1)=0$ and $z_j=D_-\pi_j$.
If the mode is regular at $r=0$ and $1/2\le s<1$, then
\begin{equation}\label{eic:zpressure}
 \|kD_k z_j\|_*\lesssim L\|k\Phi_j\|_*,\qquad
 n\|z_j\|_{s+1}\lesssim_s L\|\Phi_j\|_s .
\end{equation}
Moreover, we have
\begin{align*}
 \|\kappa D_kz_j\|_s&\lesssim_s L\|\kappa\Phi_j\|_s,\\
 \|(z_j'',kz_j',k^2z_j)\|_*&\lesssim L\|D_k\Phi_j\|_* .
\end{align*}
\end{lemma}
\begin{proof}
\emph{Step 1. The first-order equation.} We omit the index $j$, and let $g=L^2\pi-4l\Phi$. Then
\[
 z'+(n+1)z/r=\pi''+\pi'/r-n^2\pi/r^2=g,
 \qquad \frac{z(r)}r=\frac1{r^{n+2}}\int_0^r y^{n+1}g(y)\,dy
     =\int_0^1 q^{n+1}g(qr)\,dq .
\]
Indeed, $\pi=r^n A(r^2)$ gives $z=2r^{n+1}A'(r^2)$ and
$\lim_{r\to0}r^{n+1}z(r)=0$. For $0<q<1$, we have
\[
 \|g(q\,\cdot)\|_t^2
  =q^{2t-2}\int_0^q |g(y)|^2y^{1-2t}\,dy .
\]
By Minkowski's inequality, we get
\begin{align*}
 \|z/r\|_t&\le\int_0^1 q^{n+t}\,dq\,\|g\|_t
       =\frac{\|g\|_t}{n+1+t},\qquad t=0,s,s-1,\\
 \|kz/r\|_*&\le\frac{\|kg\|_*}{n+1},
\end{align*}
where the second line uses $k(r)\le k(qr)$.

\emph{Step 2. Proof of \eqref{eic:zpressure}.} Taking the inner product of the pressure equation with $r^{-2s}\pi$ and using $\pi'(1)=0$, we get
\[
 \|(r^{-s}\pi)'\|_*^2+(n^2-s^2)\|\pi/r\|_s^2+L^2\|\pi\|_s^2
     =4l\Re(\Phi,\pi)_s\le4L\|\Phi\|_s\|\pi\|_s .
\]
Therefore, $\|g\|_s\le 8L\|\Phi\|_s$. For $s=0$, the same identity gives
$\|D_k\pi\|_*^2\le4L\|\Phi\|_*\|\pi\|_*$, and therefore $\|D_k\pi\|_*\le4\|\Phi\|_*$. By $k\ge L$ and $|z|\le\sqrt2\,|D_k\pi|$, we have
\begin{align*}
 \|kg\|_*+L^2\|z\|_* &\lesssim L\|k\Phi\|_*,\\
 \|k z'\|_*&\le\|kg\|_*+(n+1)\|kz/r\|_*,\\
 \|k^2z\|_*&\le n\|kz/r\|_*+L^2\|z\|_* .
\end{align*}
Combining these inequalities with Step~1, we obtain \eqref{eic:zpressure}.

\emph{Step 3. The weight $\kappa$.} We use the same identity with $t=s$ and $t=s-1$.
Since $n^2-t^2\ge(1-t^2)n^2$, we have
\[
 \|D_k\pi\|_t\lesssim_s\|\Phi\|_t,\qquad
 \|g\|_t+L\|z\|_t\lesssim_s L\|\Phi\|_t.
\]
By $z'=g-(n+1)z/r$ and Step~1, we get
$\|D_k z\|_t\lesssim_s L\|\Phi\|_t$. Multiplying the squared bounds
by $n^2$ for $t=s$ and by $L^2$ for $t=s-1$ and adding them, we obtain the
estimate with $\kappa^2=n^2+L^2r^2$.

\emph{Step 4. The second derivative.} Differentiating the integral in Step~1, we get
\[
 (z/r)'(r)=\int_0^1 q^{n+2}g'(qr)\,dq,\qquad
 \|(z/r)'\|_*\le\frac{\|g'\|_*}{n+2}.
\]
Since $z''=g'-(n+1)(z/r)'$, we obtain
\begin{align*}
 \|z''\|_*&\le\left(1+\frac{n+1}{n+2}\right)\|g'\|_*,
 &\|g'\|_*&\le L^2\|\pi'\|_*+4L\|\Phi'\|_*
              \lesssim L\|D_k\Phi\|_* .
\end{align*}
The terms $kz'$ and $k^2z$ are bounded by \eqref{eic:zpressure}.
These identities hold for smooth regular modes and extend by approximation
in these norms.
\end{proof}

\begin{lemma}[Poloidal forcing at bounded critical frequency]\label{rw09:smallfeedback}
For any regular solution $f$ of the Dirichlet spin equation, the source $-2\nu nT(f/r)$
can be written in divergence form with a flux norm bounded by each of
\begin{align*}
 &C\nu n\|D_kf\|_{s+1},\\
 &(C\nu/n)\bigl(\|\kappa k(\rho(1-\theta)f',kf)\|_s+
 R^{-s}\|\theta\kappa kf'\|_M\bigr).
\end{align*}
If $K\le M_1$ and $d$ is sufficiently small, the solution with the source
$i(z_1+z_2)$ gives a poloidal source of flux norm at most
$(C_{M_1}/n)(\sqrt{dK}\,X_1+dKX_2)$.
\end{lemma}
\begin{proof}
\emph{Step 1. The divergence form.} We have $-2\nu nT(f/r)=G_1'+G_2$ with
\[
 G_1=-2\nu n(f'/r-2L^2f/\kappa^2),\qquad
 G_2=2\nu n(b_T'+k^2)f/r .
\]
Indeed, by the product rule, we have
\[
 (f/r)'+b_T(f/r)=f'/r-2L^2 f/\kappa^2,\qquad
 T(f/r)=\big((f/r)'+b_T(f/r)\big)'-(b_T'+k^2)f/r .
\]
Since $|b_T'|\lesssim k^2$ and $L^2r/\kappa^2\le1/r\le k$, the pair $(G_1,G_2/k)$ has flux norm at most $C\nu n\|D_k f\|_{s+1}$. For the second bound,
the coefficient of the term with $f'$ is $n/\kappa^2$, whose rescaled derivatives on the annulus
are all $O(1/n)$. Since the Fourier symbol satisfies
$m(\eta)/m(\xi)\le1+|\eta-\xi|/K$, the multiplication by smooth compactly supported coefficients
is bounded. In particular, if $f$ is the solution with the prescribed force, both flux terms are bounded by the estimate of Section~\ref{engspin:III}.

\emph{Step 2. The pressure sources for $K\le M_1$.} If $K\le M_1$ and $d$ is small, we apply the second bound and
\eqref{eic:thinspin} with $F=iz_1$ and $F=iz_2$. By \eqref{eic:zpressure} and
$\|k\Phi_2\|_*\lesssim K\|\Phi_2\|_*/R$, the flux norm is at most the first expression in
\begin{equation}\label{eic:smallK}
 \frac{C_{M_1}\nu K R^{-s}}{n L R b}
       \|kD_k(z_1+z_2)\|_*\le
 \frac{C_{M_1}}n(\sqrt{dK}\,X_1+dK X_2).
\end{equation}
Here the inequality follows from
\[
 \nu K R^{-s}/(Rb)=A\sqrt{dK},\qquad
 \nu K^2R^{-s}/(R^2b)=R^{-s}LbK\,dK .
\]
\end{proof}

\begin{lemma}[Poloidal forcing at large critical frequency]\label{rw09:largefeedback}
Let $z_j$ be as in Lemma~\ref{rw09:neumann}. The solutions of the spin equation with the sources $iz_1$ and $iz_2$ give poloidal fluxes with the respective norm bounds
\[
 C\bigl((n\sqrt K)^{-1}+n/K^2\bigr)X_1,\qquad C X_2/K .
\]
The constants are uniform in $dK$. In particular, relative to $X_1$ and $X_2$, these bounds tend to zero
as $K\to\infty$, since $1\le n\le K$.
\end{lemma}
\begin{proof}
\emph{Step 1. The weighted energy.} Let $\ScaledRadius=r/R$,
$\sigma=s+1<m_+=n+1$ and $\omega=(d+|1-\ScaledRadius^2|)^{1/2}$.
We consider the scaled spin equation $Pu=F$, $u(S)=0$, of Section~\ref{eic:q42},
now without the upper bound on $K$. For $v=\ScaledRadius^{-\sigma}u$, let
$N(v)^2=t\|D_{k,\ScaledRadius} v\|_*^2+\|\omega v\|_*^2$, where $D_{k,\ScaledRadius}=(\partial_{\ScaledRadius},k_{\ScaledRadius})$. We claim that $N(v)\lesssim Z$ if
$|(\ScaledRadius^{-\sigma}F,h)_*|\le ZN(h)$ for all $h$. After conjugation, the real form has the positive potential
$(m_+^2-\sigma^2)/\ScaledRadius^2+J^2$. In the imaginary part, we multiply by a smooth sign on the scale $d$, whose derivative is $O(d^{-1})$ and appears with the diffusion coefficient $t$. The derivative of the conjugating factor contributes at most $C_s t\|D_{k,\ScaledRadius} v\|_*^2$.
Averaging over neighboring bands of width $d$, we bound the mass in the critical band by the
mass outside it and $d^2\|v'\|_*^2$. Thus, $N(v)^2\lesssim ZN(v)+t\|D_{k,\ScaledRadius} v\|_*^2$,
and by $|\zeta|/d\ll1$ and the real part, we obtain the claim. In particular,
for $F=t\Delta_{m_+,J}g$ with zero wall value, integrating by parts, we have
$N(v)\lesssim\sqrt t\|D_{k,\ScaledRadius} g\|_\sigma$. In
the original variables, we also get $\nu\|D_k f\|_{s+1}\lesssim b\|F\|_{s+1}$.

\emph{Step 2. Smooth sources.} In the scaled variables, we claim that
\begin{equation}\label{eic:largeK}
 t n\|D_{k,\ScaledRadius} u\|_\sigma\lesssim \sqrt t\,(n^{-1}+n/K^{3/2})\|k_{\ScaledRadius}D_{k,\ScaledRadius} F\|_* .
\end{equation}
For the source away from $\ScaledRadius=1$, we use $\omega\gtrsim 1+\ScaledRadius$ and
$\ScaledRadius^{1-s}/[(1+\ScaledRadius)(n^2+J^2\ScaledRadius^2)]\lesssim n^{-2}$. For the annular part $F_c$,
let $D_F=\|F_c'\|_2+K\|F_c\|_2\lesssim K^{-1}\|k_{\ScaledRadius}D_{k,\ScaledRadius} F\|_*$, so that
$\|F_c\|_\infty\lesssim K^{-1/2}D_F$. If $Kd\ge1$, by the duality of Step~1
in this annulus, we have $t\|D_{k,\ScaledRadius} u\|_\sigma\lesssim K^{-1}\|F_c\|_2
\le K^{-2}D_F\le\sqrt{t/K}D_F$. If $Kd\le1$, let
$g=\chi((1-\ScaledRadius)/d) F_c/(i\operatorname{sgn}(l)(1-\ScaledRadius^2)-\zeta)$
with $\chi=0$ near zero and $\chi=1$ outside the double layer. Then
\begin{align*}
 t\|D_{k,\ScaledRadius} g\|_\sigma
 &\lesssim t d^{-1}D_F
 +t\|F_c\|_\infty
 \left(\int_{|\ScaledRadius-1|>d}|\ScaledRadius-1|^{-4}\,d\ScaledRadius\right)^{1/2}\\
 &\lesssim(d^2+\sqrt{t/K})D_F\lesssim\sqrt{t/K}\,D_F ,
\end{align*}
where we used $dK\le1$ in the last inequality. The remaining source
in the band satisfies $\|\omega^{-1}(1-\chi)F_c\|_\sigma\lesssim K^{-1/2}D_F$, and for
the viscous error $t\Delta_{m_+,J}g$, we use Step~1.
This proves \eqref{eic:largeK}.

\emph{Step 3. Conclusion.} For $F(\ScaledRadius)=iz_1(R\ScaledRadius)/(LR^2)$,
\[
 \|k_{\ScaledRadius}D_{k,\ScaledRadius} F\|_*=
 \frac{\|kD_k z_1\|_*}{LR},\qquad
 \nu\|D_k f\|_{s+1}=LR^{3-s}t\|D_{k,\ScaledRadius}u\|_\sigma .
\]
By \eqref{eic:largeK} and \eqref{eic:zpressure},
\begin{align*}
 \nu n\|D_k f\|_{s+1}
 &\lesssim R^{2-s}\sqrt t\,(n^{-1}+n/K^{3/2})\|kD_k z_1\|_*\\
 &\lesssim [(n\sqrt K)^{-1}+n/K^2]X_1 .
\end{align*}
For $iz_2$, the pressure estimate is global. Only $\Phi_2$ is
localized at $r\asymp R$, and Step~1 gives
\[
 \nu n\|D_k f\|_{s+1}\lesssim bn\|z_2\|_{s+1}
 \lesssim bL\|\Phi_2\|_s\lesssim bLR^{-s}\|\Phi_2\|_*=X_2/K .
\]
\end{proof}

\begin{lemma}[Pressure with prescribed wall flux]\label{rw09:wallpressure}
Suppose that $\Delta_{n,l}\pi_b=0$ and $\pi_b'(1)=g_b$. The spin source
$z_b=D_-\pi_b$ satisfies
\[
 \|z_b\|_{s+1}\lesssim L^2p^{-5/2}|g_b|,\qquad
 \|\kappa z_b\|_s\lesssim\sqrt p\,|g_b|.
\]
The corresponding flux in the poloidal equation has norm at most $Cb\sqrt p\,|g_b|$.
\end{lemma}
\begin{proof}
In the coupled problem, $g_b=i\nu W(1)$. We have $z_b=g_b I_{n+1}(Lr)/I_n'(L)$. By the power series and the recurrence for the derivative, at $z=L$, we have
\[
 \frac{I_{n+1}(z)}{I_n(z)}\le \frac{z}{2(n+1)},\qquad
 I_n'(z)=I_{n+1}(z)+\frac{n}{z}I_n(z).
\]
Therefore, $I_{n+1}(L)/I_n'(L)\le \min(1,L^2/[2n(n+1)])\lesssim L^2/p^2$. For
$h=I_{n+1}(Lr)/I_{n+1}(L)$, by the minimizing property for the Dirichlet problem and a
cutoff of width $c/p$, the energy is $O(p)$, and therefore
$\|h\|_*\lesssim p^{-1/2}$. By monotonicity, $h(1/2)\lesssim p^{-1/2}$,
and by the power series with positive coefficients, $h(r)\le(2r)^{n+1}h(1/2)$ for $r\le1/2$.
This gives the two bounds for $z_b$. By Lemma~\ref{rw09:largefeedback} and $nL^2\le p^3$, the norm of the poloidal flux is bounded by
$Cb n\|z_b\|_{s+1}\lesssim b\sqrt p |g_b|$.
For $g_b=i\nu W(1)$, the trace term in \eqref{eic:poloidal} is exactly $\sqrt p\,|g_b|$. The
same trace bound also follows from the interior terms alone, if we average $W$ over a wall interval of length $c/p$ and integrate
$W'$ using $\int_0^{c/p}\rho(1-\WallDistance)^{-2}d\WallDistance\lesssim1/p$.
\end{proof}

\begin{proposition}[Coupled interior estimate and velocity reconstruction]\label{rw09:coupled}
Assume \eqref{engin:range}. Let $C_0$ be sufficiently large, and suppose that either
\[
 \nu L^3\ge C_0\quad\text{and}\quad R\ge\nu L^2,
 \qquad\text{or}\qquad R^2\ge C_0\sqrt{t_0}.
\]
Define the data norm
\begin{align*}
 \mathcal E={}&\mathcal B(F_1,F_2/k)+\Gamma\|\kappa^{-1}D_kF_3\|_*+
 b\|F_4\|_s\\
 &+\mathcal B(\kappa H_1)+\Gamma\|(H_2'',kH_2',k^2H_2)\|_*+
 b\|\kappa D_k H_3\|_s .
\end{align*}
The coupled problem has a unique solution. Both the poloidal norm
$\mathcal X(\Phi)+\nu\sqrt p\,|W(1)|$ and the norm of the circular velocity on the left-hand side of
\eqref{engspin:IIIest} are at most $C\mathcal E$. For physical data,
\eqref{engrec:lapgraph} gives the corresponding estimate for the velocity.
\end{proposition}
\begin{proof}
\emph{Step 1. The choice of the constants.} Let $C_I$ be the constant of Proposition~\ref{rw09:clamped}. By Lemmas~\ref{rw09:smallfeedback}, \ref{rw09:largefeedback}
and~\ref{rw09:wallpressure}, the volume and boundary parts of the pressure give a poloidal flux of norm at most
\[
  a(K,d)(X_1+X_2)+Cb\,\nu\sqrt p\,|W(1)|,\quad
  a(K,d)=
  \begin{cases}
    C_{M_1}(\sqrt{dK}+dK),&K\le M_1,\\
    C(K^{-1/2}+K^{-1}),&K>M_1 .
  \end{cases}
\]
We first fix $M_1$ so that $C_Ia<1/8$ for
$K>M_1$. By $d^3=t_0/R^4$, we have
\begin{align*}
 R\ge\nu L^2,\quad \nu L^3\ge C_0
     &\quad\Longrightarrow\quad d^3\le (\nu L^3)^{-3}\le C_0^{-3},\\
 R^2\ge C_0\sqrt{t_0}
     &\quad\Longrightarrow\quad d^3\le C_0^{-2}.
\end{align*}
Therefore, $b=Rd\le d\le C_0^{-2/3}$. We take $C_0$ large enough so that
\[
 C_IC_{M_1}\big(M_1^{1/2}C_0^{-1/3}+M_1C_0^{-2/3}\big)<1/8,
 \qquad C_IC C_0^{-2/3}<1/8 .
\] The constants of the auxiliary and clamped estimates are uniform
under this choice.

\emph{Step 2. The strong sources.} Let $S$ denote the solution operator of the clamped problem in Proposition~\ref{rw09:clamped},
and let $\mathcal N(\Psi)=\mathcal X(\Psi)+\nu\sqrt p\,|(T\Psi)(1)|$.
We apply \eqref{eic:poloidal} to $F_3$ and $F_4$ separately and add the solutions:
\[
 \Phi_*=S(F_3+F_4),\qquad
 \mathcal N(\Phi_*)\le C_I\big(\Gamma\|\kappa^{-1}D_kF_3\|_*+b\|F_4\|_s\big).
\]

\emph{Step 3. The pressure as an operator.} For a clamped displacement $\Psi$, let $Q[\Psi]$ be the divergence
source given by its pressure, that is, we solve the pressure problem with the displacement
$\Psi$ and the wall datum $i\nu(T\Psi)(1)$, and insert the corresponding circular velocity in
$-2\nu n T(f/r)$. Let $q_H$ be the divergence source given by the
circular velocity with the sources $H_1,H_2,H_3$ alone. By Lemma~\ref{rw09:smallfeedback}
and \eqref{engspin:IIIest}, we have $\|q_H\|_{\mathscr F}\lesssim\mathcal E$, where
$\mathscr F$ is the completion of the divergence sources for the quotient norm
\[
 \|q\|_{\mathscr F}=\inf_{q=j_1'+j_2}\mathcal B(j_1,j_2/k).
\]
At fixed parameters the multiplier and the wall weight have positive
lower bounds. Thus convergence in the flux norm implies distributional
convergence of the sources on $(0,1)$, and the kernel of
$(j_1,j_2/k)\mapsto j_1'+j_2$ is closed.
The pressure and circular equations are linear in $\Psi$, the volume
bound holds for each admissible decomposition of $\Psi$, and the boundary
bound uses the full trace $(T\Psi)(1)$. Therefore, by Step~1, we have
\[
 \|Q[\Psi]\|_{\mathscr F}\le a(K,d)\inf_{\Psi=\Psi_1+\Psi_2}(X_1+X_2)
             +Cb\,\nu\sqrt p\,|(T\Psi)(1)|
 \le(a+Cb)\mathcal N(\Psi).
\]

\emph{Step 4. The fixed point.} Let $S_{\rm div}$ be the restriction of $S$ to $\mathscr F$.
The divergence source $q$ and the full displacement satisfy
\begin{align*}
 q_0&=F_1'+F_2+q_H+Q[\Phi_*],&
 \mathcal Rq&=Q[S_{\rm div}q],\\
 q&=q_0+\mathcal Rq,& \Phi&=\Phi_*+S_{\rm div}q.
\end{align*}
By $\|F_1'+F_2\|_{\mathscr F}\le\mathcal B(F_1,F_2/k)$ and Steps~2 and~3, we have $\|q_0\|_{\mathscr F}\lesssim\mathcal E$.
Applying \eqref{eic:poloidal} to $q$ and using Step~1, we get
\[
 \|\mathcal Rq\|_{\mathscr F}\le C_I(a+Cb)\|q\|_{\mathscr F}
       \le\tfrac14\|q\|_{\mathscr F},\qquad
 q=\sum_{j\ge0}\mathcal R^j q_0 .
\]
Therefore, $\|q\|_{\mathscr F}\le\tfrac43\|q_0\|_{\mathscr F}$, and
\[
 \mathcal X(\Phi)+\nu\sqrt p\,|W(1)|
 \le\mathcal N(\Phi_*)+\mathcal N(S_{\rm div}q)
 \le\mathcal N(\Phi_*)+C_I\|q\|_{\mathscr F}\lesssim\mathcal E .
\]

\emph{Step 5. The circular velocity.} We place $iz_b$ in the
$H_1$ term of \eqref{engspin:IIIest} and use
$\mathcal B(\kappa z_b)\lesssim\|\kappa z_b\|_s\lesssim\nu\sqrt p\,|W(1)|$.
We place $iz_1$ in $H_2$ and $iz_2$ in $H_3$. By
Lemma~\ref{rw09:neumann}, the volume pressure terms are bounded by
\[
 \Gamma L\|D_k\Phi_1\|_*=X_1,\qquad bL\|\kappa\Phi_2\|_s\lesssim X_2 .
\]
Using these bounds in \eqref{engspin:IIIest}, we obtain the estimate for the circular velocity.

\emph{Step 6. The physical data.} For a smooth unprojected physical force, $(F_1,F_2)$ and $H_1$ are the
rough decomposition of $-g$ and $H_F$ in \eqref{engrec:data}. We can also
take $F_4=-g$ and $H_3=H_F$, or $F_3=-g$ and $H_2=H_F$. By
\eqref{engrec:strong}--\eqref{engrec:strongZ}, the corresponding force norms are bounded even if the data have a nonzero wall trace.
For fixed smooth physical data, the Stokes principal part has index zero, and
the remaining bounded terms preserve this index, since the
resolvent is compact. A homogeneous physical solution gives a solution of the coupled
homogeneous equations, which is zero, and by \eqref{engrec:velocity},
the physical kernel is zero. Therefore, the physical resolvent exists, and its
reduced solution equals the unique coupled solution. In particular, the reconstructed velocity
satisfies the divergence, no-slip and momentum equations, including the
wall flux of the pressure. By density, \eqref{engrec:lapgraph} extends to the completed data.
\end{proof}

\begin{lemma}[Exterior observation]\label{rw09:exterior}
Under the assumptions of Proposition~\ref{rw09:coupled}, let
$A_0=R^{-s}\sqrt{\nu L}$, $0<\delta\le1-s$, $\eta=(Lr+R/r)^{-\delta}$ and
$\xi=1+\eta$. Choose the critical cutoffs and the support of $\Phi_2$
inside $(R/2,r_1)$ and take a decomposition with
$X_1+X_2\lesssim\mathcal E$ as furnished by the proposition. Then
\[
 A_0\|\xi D_k\Phi_1\|_*\lesssim\mathcal E+
 (A_0/L)\|\mathbf1_{r>r_1}\eta F_3/r\|_*,
 \qquad r_1=(3R-R^2)/2 .
\]
\end{lemma}
\begin{proof}
\emph{Step 1. Localization.} This choice of supports is possible since $(r_1-R)/R=(1-R)/2\gtrsim_{c_0}1$.
Let $\chi$ be a cutoff increasing from zero to one between $r_1$ and $r_1+aR$
with a small fixed $a=a(c_0)$. On this interval, we have $\Phi=\Phi_1$, $r\asymp R$ and
$\eta\lesssim1$. For $r>r_1$, we have $|\Re\lambda-r^2|\gtrsim r^2$.
The function $v=\chi\Phi$ satisfies
\[
 (T+c_\lambda)v=[T,\chi]\Phi+
 \frac{\chi}{il(\lambda-r^2)}(F_1'+F_2+F_3+F_4+\nu TU-2\nu nT(f/r)),
 \quad c_\lambda=4n^2/[\kappa^2(\lambda-r^2)].
\]
Here $\Re c_\lambda\le0$ on the support of $v$.

\emph{Step 2. The energy inequality.} Let $z=\eta v$ and $q=(\log\eta)'$. In $r\,dr$, the second-order part of $-T$ satisfies
\[
 \Re\int v'(\eta^2\bar v)'r\,dr=\int(|z'|^2-q^2|z|^2)r\,dr.
\]
For the remaining first derivative, integrating by parts, we get
\begin{align*}
 \Re\int \frac{2L^2r}{\kappa^2}v'\eta^2\bar v\,r\,dr
 &=\int\frac{L^2r^2}{\kappa^2}\big((|z|^2)'-2q|z|^2\big)\,dr\\
 &=-\int\left(\frac{2n^2L^2}{\kappa^4}
             +\frac{2L^2r q}{\kappa^2}\right)|z|^2r\,dr .
\end{align*}
Here the boundary terms vanish, since $v$ is zero at the wall and near the axis. Let $u=(Lr/n)^2$. By $|rq|\le\delta$, the ratios of the three errors to $k^2$ satisfy
\[
 \frac{2u}{n^2(1+u)^3}\le\frac8{27},\qquad
 \frac{q^2}{k^2}\le\delta^2,\qquad
 \frac{2L^2r|q|}{\kappa^2 k^2}
    \le\frac{2\delta u}{n^2(1+u)^2}\le\frac\delta2 .
\]
Since $\delta\le1/2$ and $\Re c_\lambda\le0$, we obtain
\[
 -\Re\big((T+c_\lambda)v,\eta^2v\big)_*
 \ge \|z'\|_*^2+
     (1-8/27-\delta^2-\delta/2)\|kz\|_*^2 .
\]
The factor in parentheses is positive. By $\eta v'=z'-qz$ and $|q|\le \delta k$, the same form bounds $\|\eta D_k v\|_*^2$.

\emph{Step 3. The right-hand side.} Since $r\asymp R$ on the support of $\chi'$, the term $[T,\chi]\Phi$ is bounded by the estimate for $D_k\Phi_1$. For $b_0=\chi/[il(\lambda-r^2)]$, we have
$|b_0|+|b_0'|/k\lesssim(Lr^2)^{-1}$. For the
ordinary flux and the viscous terms, we need
\[
 \sup_{r>r_1}(A_0/L)\eta r^{s-2}/\rho\lesssim1.
\]
Away from a fixed wall collar, this follows from $\rho\asymp1$, $\eta\le(r/R)^\delta$,
$s+\delta\le1$ and $\sqrt{t_0}/R^2\le1$. On the collar, we have $r\asymp1$,
$\eta\lesssim_{\ell_0}1$ and $R^{-s}\sqrt{t_0}/m\lesssim1$ by $t_0^{1/4}\le R$.
We write $b_0F_1'=(b_0F_1)'-b_0'F_1$ and
\[
b_0Tg=(b_0g')'
+(b_0 b_T-b_0')g'-b_0k^2g,\qquad g=U,\ f/r .
\]
For
$U-W$, we use \eqref{engrec:B}, and for the spin term, $n|D_k(f/r)|\lesssim\kappa k|D_k f|$.
For $F_4$, the coefficient is $(A_0/L)\eta r^{s-2}/k
\lesssim\sqrt{t_0}/R\le b$, since $t_0\le R^4$. For $F_3$, we use
$1/(r^2k)\le1/r$. This proves the estimate for $\xi D_k\Phi_1$.

For a physical force with two derivatives, we have
$F_3=-g$, and by \eqref{engrec:curl},
\[
|g/r|\lesssim |n C_F/r|+L|F_3'|+L^2|F_h|+L|n F_3/r| ,
\]
where $F_3$ on the right-hand side denotes the axial component of the
vector force. The angular derivatives of these scalar components occur in the Cartesian Hessian of the force. Therefore, the additional term is bounded by
$R^{-s}\sqrt{\nu/L}\|\xi\nabla_l^2 F\|_{2,n}$, even if
$LR\to0$ and $\sup\xi$ grows. No derivative of the characteristic function
appears in the estimate.
\end{proof}

\section[The axis, wall and exterior spectrum]{The exterior, axial and wall resolvent estimates}
\label{engout:section}

Let $l$ be a nonzero axial frequency, $L=|l|\ge\ell_0>0$,
$\mu=\nu L^2\le2$ and $1/2\le s<1$. Let $a=\Re\lambda$,
$A=il(\lambda-r^2)$ and
$\|u\|_t^2=\int_0^1|u|^2r^{1-2t}\,dr$. At the angular frequency
$n$, let $N=|n|$, and for $N\ge1$, let
\[
 \kappa^2=N^2+L^2r^2,\quad k=\kappa/r,\quad
 p=(1+N^2+L^2)^{1/2},\quad D_k=(\partial_r,k),
 \qquad \gamma=L^2r^2/\kappa^2.
\]
We use the radial operators
\[
 \Delta_{m,l}=\partial_r^2+r^{-1}\partial_r-m^2/r^2-L^2,
 \qquad T=\Delta_{N,l}-2\gamma r^{-1}\partial_r,
 \qquad S=\Delta_{N,l}+2\gamma r^{-1}\partial_r ,
\]
on functions which are regular at the axis. The velocity problem is
\begin{equation}\label{engout:vel}
 (A-\nu\Delta_l)V-2(\PlanePoint\cdot V_h)e_3+\nabla_l P=F,
 \qquad \operatorname{div}_l V=0,\qquad V|_{r=1}=0.
\end{equation}
Here and in the inner products of vectors, the measure is the area measure on the disk.
We set $\Phi=-i\PlanePoint\cdot V_h$, so that $V_r=i\Phi/r$.

We estimate \eqref{engout:vel} in Regions I, II and IV of Section~\ref{eng:atlas}. In Region I, the velocity energy controls the shear term $2(\PlanePoint\cdot V_h,V_3)$. In Region II, the critical radius approaches the axis, and the Cartesian component of angular order zero requires a separate estimate. In Region IV, we first solve the Dirichlet problem for the radial variables and then cancel the wall derivative of the displacement. We take $\nu$ and $\epsilon$ sufficiently small, depending on the exponents, the axial period and the fixed regional constants.
The common strip $|l\Im\lambda|\le\epsilon\sqrt{\nu L}$ is admissible in both rows of Region I, since
\[
 \nu L^3\ge4\ \Longrightarrow\ \sqrt{\nu L}\le\mu/2,\qquad
 \nu L^3\le4\ \Longrightarrow\ \sqrt{\nu/L}\le2L^{-2}.
\]

\subsection{Uniform no-slip energy on both left spectral tails}
\label{engout:tails}

\begin{lemma}[No-slip energy on the left spectral tails]\label{rw10:tailenergy}
Let $(V,P)$ solve \eqref{engout:vel} at any angular frequency, and let $\mathscr D_V=\nu\|\nabla_l V\|_2^2$, $Q=|(F,V)|$ and $R=\|rV\|_2$. For arbitrary $F$, we have
\begin{align}
 \nu L^3\ge4,\ a\le\mu^2,\quad |l\Im\lambda|\le\epsilon\mu
 &\quad\Longrightarrow\quad
 \mathscr D_V\le80Q,\qquad R^2\le C\mu Q;\label{engout:highleft}\\
 \nu L^3\le4,\ b=-a\ge L^{-2},\quad
 |l\Im\lambda|\le\epsilon\sqrt{\nu L}
 &\quad\Longrightarrow\quad
 \mathscr D_V+L\|\sqrt{b+r^2}V\|_2^2\le C Q.\label{engout:lowleft}
\end{align}
\end{lemma}
\begin{proof}
\emph{Step 1. The shear term.} Let $a_h=\|V_h\|_2^2$ and $a_z=\|V_3\|_2^2$.
By the no-slip condition, we can extend $V_h$ by zero. By Plancherel's theorem and $\operatorname{div}_{\PlanePoint} V_h=-ilV_3$, we have
\begin{align*}
 \|D_{\PlanePoint} V_h\|_2^2
 &=\int_{\mathbb R^2}|\xi|^2|\widehat V_h(\xi)|^2d\xi
 \ge \int_{\mathbb R^2}|\xi\cdot\widehat V_h(\xi)|^2d\xi=L^2a_z,\\
 \mathscr D_V&=\nu\|D_{\PlanePoint}V\|_2^2+\mu(a_h+a_z)\ge\mu(a_h+2a_z).
\end{align*}
For $B=2(\PlanePoint\cdot V_h,V_3)$, by the Cauchy--Schwarz inequality, we get
\[
 |B|^2\le4\min\{a_h\|rV_3\|_2^2,a_z\|rV_h\|_2^2\}
 \le\frac{4a_ha_zR^2}{a_h+a_z}
 \le c_* (\mathscr D_V/\mu)R^2,\qquad c_*=\frac4{(1+\sqrt2)^2}.
\]
Here the last inequality follows from
$(a_h+a_z)(a_h+2a_z)-(1+\sqrt2)^2a_ha_z=(a_h-\sqrt2\,a_z)^2$.

\emph{Step 2. Proof of \eqref{engout:highleft}.} Taking the inner product of \eqref{engout:vel} with $V$, we get
\[
 \mathscr D_V-l\Im\lambda\,\|V\|_2^2+il\big(a\|V\|_2^2-R^2\big)=B+(F,V).
\]
Here the pressure term vanishes by $\operatorname{div}_l V=0$ and $V|_{r=1}=0$. By
$|l\Im\lambda|\le\epsilon\mu$, $a\le\mu^2$ and $\mu\|V\|_2^2\le \mathscr D_V$, we obtain
\[
 (1-\epsilon)\mathscr D_V\le |B|+Q,\qquad
 R^2\le\mu \mathscr D_V+(|B|+Q)/L .
\]
We claim that $|B|\le0.95\mathscr D_V+Q$. Otherwise, let $y=|B|/\mathscr D_V$. By the bound for $B$ and $\mu L\ge4$, we have
\[
 y>0.95,\qquad y^2<c_*\bigl[1+(2y-0.95)/4\bigr].
\]
This is a contradiction, since the second inequality fails at $y=0.95$, and the derivative of its left-hand side exceeds that of its right-hand side for every larger $y$.
Therefore, $(0.05-\epsilon)\mathscr D_V\le2Q$. For $\epsilon\le1/40$, we get $\mathscr D_V\le80Q$, and by the bound for $R^2$ and $L^{-1}\le\mu/4$, we get $R^2\lesssim\mu Q$.

\emph{Step 3. Proof of \eqref{engout:lowleft}.} Let $P_b=L\int_D(b+r^2)|V|^2$. Taking the imaginary part with the sign of $l$ and using $L\sqrt b\ge1$, we get
\[
 |B|\le\int_D r|V|^2\le\frac{P_b}{2L\sqrt b}\le\tfrac12 P_b,
 \qquad P_b\le Q+|B|\le Q+\tfrac12 P_b .
\]
Since $|\Im\lambda|\le\epsilon\sqrt{\nu/L}\le2\epsilon L^{-2}\le2\epsilon b$, taking the real part, we obtain
$\mathscr D_V\le Q+|B|+2\epsilon P_b\le (2+4\epsilon)Q$.
\end{proof}

\begin{lemma}[Lower bound for the scalar wall moment]\label{rw10:tailmoment}
Assume either set of assumptions in Lemma~\ref{rw10:tailenergy}. Let $(K,dm)=(T,r\kappa^{-2}\,dr)$ for $N\ge1$, or $(K,dm)=(\AxisPoloidalOp,r\,dr)$ with $k^2=r^{-2}+L^2$ for the axisymmetric poloidal mode, and let $\MeasureDensity=dm/dr$. Then the regular pair
\[
 (A-\nu K)w=0,\quad w(1)=1,\qquad K\psi=w,\quad \psi(1)=0
\]
satisfies
\begin{equation}\label{engout:momentidentity}
  \|w\|_m^2\le C \MeasureDensity(1)|\psi'(1)|.
\end{equation}
If $0<h\le1$ and $\|w'\|_{L^2(1/2,1)}\le C h^{-1/2}$, then $|\psi'(1)|\gtrsim h$.
\end{lemma}
\begin{proof}
\emph{Step 1. The square of $K\psi$.} Let $E=\|D_k\psi\|_m^2$, $Z=\|(L/k)\psi'\|_m^2$,
$D_b=\nu\|w\|_m^2$ and $R_b=\|rD_k\psi\|_m$. Since
$K=-K_0-L^2$ with $K_0$ nonnegative on the Dirichlet form domain,
expanding $\|K\psi\|_m^2$, we get
\[
 D_b/\mu=E+(K_0\psi,\psi)_m+L^{-2}\|K_0\psi\|_m^2\ge E+Z.
\]

\emph{Step 2. Green's formula.} With the inner product linear in the first entry, by Green's formula, we have
\begin{align*}
 (Kw,\psi)_m&=(w,K\psi)_m+
   [\MeasureDensity(w'\bar\psi-w\bar\psi')]_0^1
   =\|w\|_m^2-\MeasureDensity(1)\overline{\psi'(1)},\\
 (AK\psi,\psi)_m
 &=-\int A|D_k\psi|^2\,dm-\int A'\psi'\bar\psi\,dm .
\end{align*}
Since $A'=-2ilr$ and $Aw=\nu Kw$, we obtain
\[
 D_b+\int A|D_k\psi|^2\,dm
 =\nu \MeasureDensity(1)\overline{\psi'(1)}+2il\int r\psi'\bar\psi\,dm.
\]

\emph{Step 3. The energy argument.} Let $Q_b$ and $|B_b|$ be the absolute values of the two terms on the right-hand side. As in Step~1 of the proof of Lemma~\ref{rw10:tailenergy}, applied to $k\psi$ and $(L/k)\psi'$, we have
$|B_b|^2\le c_*(D_b/\mu)R_b^2$.
Taking the real part and the imaginary part with the sign of $l$, we get the inequalities of that proof for
$(D_b,R_b,B_b,Q_b)$. In the second case, we use instead
$|B_b|\le L\|\sqrt{b+r^2}D_k\psi\|_m^2/(2L\sqrt b)$.
In both cases, we obtain $D_b\lesssim Q_b$, which is \eqref{engout:momentidentity}.

\emph{Step 4. The lower bound.} For $1-ch<r<1$, by the Cauchy--Schwarz inequality, we have $|w(r)-1|\le (ch)^{1/2}\|w'\|_{L^2(1/2,1)}\le C\sqrt c$. We take $c$ small enough so that $C\sqrt c\le1/2$. On this interval, the density is comparable to $\MeasureDensity(1)$, and the lower bound follows from \eqref{engout:momentidentity}.
\end{proof}

\subsection{The angular order at the axis}
\label{engout:axis-order}
By conjugation, which also changes the sign of
$l$, it suffices to consider $n\ge1$. Let $v=V_\theta-iV_r$ and $u=\Phi/r$. The two horizontal
Cartesian circular components have the radial coefficients $v$ and $v-2u$
and the angular orders $n+1$ and $n-1$, up to constant phases.
In particular, $u(0)$ can be nonzero if $n=1$. For example, for $n=1$, let
$\Phi=r\chi(r)$ with a smooth cutoff $\chi$ equal to one near zero and to zero
near the wall, and let
\[
 V_r=i\Phi/r,\qquad V_\theta=-n\Phi'/\kappa^2,\qquad
 V_3=-lr\Phi'/\kappa^2 .
\]
On $\{\chi=1\}$, we have $u=1$ and $v=1-(1+L^2r^2)^{-1}$.
Without the factor $e^{ilz}$, the Cartesian combinations are
\[
 V_1+iV_2=i e^{2i\theta}v,\qquad
 V_1-iV_2=-i(v-2u).
\]
The first is a smooth multiple of $(X_1+iX_2)^2$, and the second is
smooth in $r^2$. The divergence vanishes, since
$nV_\theta+lrV_3=-\Phi'$. However, since $u(0)\ne0$, we have
\[
 \|u/r\|_{s,(0,\varepsilon)}^2
   =\int_0^\varepsilon r^{-1-2s}\,dr=\infty
\]
for sufficiently small $\varepsilon>0$.
Defining $F$ by \eqref{engout:vel} with $P=0$, we also get smooth
data for the resolvent problem.

\begin{lemma}[Cancellation at the lowest Cartesian angular order]\label{rw10:axisorder}
Suppose that $\Phi(1)=0$, and let $W=T\Phi$, $U=r\Delta_{n-1,l}(\Phi/r)$
and $B=U-W$. Then
\begin{equation}\label{engout:spin-difference}
 L^2\|u\|_s+\|D_k B\|_s\le C_s\|W/r\|_s .
\end{equation}
For a divergence-free velocity, we also have
\begin{align}
 \Delta_{n-1,l}(v-2u)&=\Delta_{n+1,l}v+4nv/r^2-2U/r,\nonumber\\
 lr\Delta_{n,l}V_3&=-U'+nU/r-n\Delta_{n+1,l}v
              +(2n/r)[v'-(n+1)v/r].\label{engout:laprec}
\end{align}
\end{lemma}
\begin{proof}
\emph{Step 1. The bound for $u$ if $n\ge2$.} Substituting $\Phi=ru$, we get
\[
 -W/r=-u''-(3-2\gamma)u'/r
       +[L^2+(n^2-1+2\gamma)/r^2]u .
\]
Let $n\ge2$, so that $u=O(r^{n-1})$ at zero, and let $w=r^{1-2s}$. By $u(1)=0$, taking the inner product of the first two terms with $u$ in $L^2(w\,dr)$, the real part is
\[
 \|u'\|_s^2+\int_0^1 (\gamma-1-s)(|u|^2)'r^{-2s}\,dr.
\]
Integrating by parts once more, where the boundary term vanishes by
$r^{-2s}|u|^2=O(r^{2(n-1-s)})$ at zero, and using
$r\gamma'=2\gamma(1-\gamma)$, we obtain
\begin{align*}
 \Re(-W/r,u)_s
 &=\|u'\|_s^2+L^2\|u\|_s^2+\int_0^1 C(r)|u/r|^2w\,dr,\\
 C(r)&=n^2-1+2\gamma-r\gamma'+2s(\gamma-1-s)\\
     &=n^2-1-2s-2s^2+2s\gamma+2\gamma^2 .
\end{align*}
We also have
$\|u'\|_s^2-s^2\|u/r\|_s^2=\|(r^{-s}u)'\|_*^2\ge0$ and
$C(r)+s^2\ge n^2-(1+s)^2>0$. Therefore,
\[
 L^2\|u\|_s^2\le \Re(-W/r,u)_s\le\|W/r\|_s\|u\|_s .
\]

\emph{Step 2. The bound for $u$ if $n=1$.} Let $\ScaledRadius=Lr$. Then $-W/r=L^2\mathcal P u$ with
\[
 \mathcal P=-b^{-1}\partial_{\ScaledRadius}(b\partial_{\ScaledRadius})+1+2/(1+\ScaledRadius^2),
 \qquad b=\ScaledRadius^3/(1+\ScaledRadius^2).
\]
By the modified Bessel equation, $I_1'$ and $-K_1'$ are the regular and the decaying positive solutions on the half-line.
By the maximum principle, the positive Dirichlet Green kernel on $(0,L)$ is bounded by the
kernel on the half-line, which, relative to $dy$, is bounded by
\[
 C b(y)I_1'(\min(\ScaledRadius,y))[-K_1'(\max(\ScaledRadius,y))]
 \le C\min(y,1)e^{-c|\ScaledRadius-y|}.
\]
Here the two factors are of orders $1$ and $\ScaledRadius^{-2}$ at zero, and
of orders $e^{\ScaledRadius}/\sqrt \ScaledRadius$ and $e^{-\ScaledRadius}/\sqrt \ScaledRadius$ at infinity. After conjugation to $L^2(d\ScaledRadius)$,
the kernel is Hilbert--Schmidt on $(0,1)^2$, since
$\int_0^1 \ScaledRadius^{1-2s}d\ScaledRadius\int_0^1 y^{1+2s}dy<\infty$.
If one variable is less than one and the other is greater than one, we use the same integrals and the exponential decay,
and on $(1,\infty)^2$, we use Schur's test. This gives $L^2\|u\|_s\lesssim_s\|W/r\|_s$ for $n=1$.

\emph{Step 3. The bound for $B$.} By a direct computation, we have
\[
 B'+dB=-2n^2W/(r\kappa^2)+2L^2u,\qquad
 d=(n+2)/r+L^2r/n .
\]
Here $B=O(r^n)$ at the axis, including $n=1$. Let $w_s=r^{1-2s}$.
Integrating $w_s d (|B|^2)'$ by parts, we get
\[
 \|B'+dB\|_s^2=\|B'\|_s^2+[w_s d |B|^2]_0^1
 +\int\big[d^2-d'-(1-2s)d/r\big]|B|^2w_s\,dr.
\]
The boundary term at the axis vanishes, since $n>s$. With $a=n+2$ and $c=L^2/n$, we have
\[
 d^2-d'-(1-2s)d/r
 =\frac{a(a+2s)}{r^2}+2c(a-1+s)+c^2r^2\ge k^2 .
\]
By the estimate for $L^2\|u\|_s$, we obtain the bound for $\|D_k B\|_s$.

\emph{Step 4. The identities.} Let $D^-_j=\partial_r-j/r$. The first identity in \eqref{engout:laprec} follows from $[(n+1)^2-(n-1)^2]/r^2=4n/r^2$. For the second, the divergence equation gives $lV_3=-D^-_{n-1}u-nv/r$, and we have
\begin{align*}
 r\Delta_{n,l}D^-_{n-1}u
 &=rD^-_{n-1}\Delta_{n-1,l}u=rD^-_{n-1}(U/r)=U'-nU/r,\\
 r\Delta_{n,l}(v/r)
 &=\Delta_{n+1,l}v-\tfrac2r\big(v'-(n+1)v/r\big).
\end{align*}
In the weighted norm of the
Laplacian of the velocity, the terms of \eqref{engout:laprec} other than $W'$ and
$\kappa\Delta_{n+1,l}v$ are bounded by
$\|kW\|_s+\|kD_kv\|_s$. In particular,
$\kappa n/r^2\le k^2$, so that the constants are uniform in $n$.
\end{proof}

\subsection{Second-order estimates through the axial critical point}
\label{engout:center}
Let $t_0=\nu/L$ and $R_0=t_0^{-1/2}$, and suppose that
\[
 \nu L^3\le C_0,\qquad -L^{-2}\le a\le C_0\sqrt{t_0},
 \qquad |l\Im\lambda|\le\epsilon\sqrt{\nu L}.
\]
For $N\ge1$, we define the wall weights
\[
 \beta=\min\{1,(p/R_0)^{(1-s)/2}\},\qquad
 \rho=\min\{1,\beta[1+R_0(1-r)]\}.
\]

\begin{lemma}[Dirichlet estimate at the axial critical point]\label{rw10:axscalar}
Let $N\ge1$. The regular Dirichlet solution of
$(A-\nu S)y=f$ satisfies
\begin{equation}\label{engout:center-scalar}
 \nu\big(\|\rho r\kappa Sy\|_s+\|\kappa^2D_ky\|_s\big)
 \le C_{s,C_0}\|\rho r\kappa f\|_s .
\end{equation}
\end{lemma}
\begin{proof}
\emph{Step 1. The energy estimates.} Let $b=r\kappa^2$ and $dm=b r^{2(1-s)}dr$, so that $S=b^{-1}(b\partial_r)'-k^2$. We set
\[
 (M,G,H,F)=(\|y\|_m,\|D_ky\|_m,\|ry\|_m,\|f\|_m),
 \qquad a_\pm=\max(\pm a,0).
\]
For a positive weight $h$, integrating by parts, we have
\[
 \Re\int(-Sy)\bar y\,bh^2dr=
 \int b\big(|(hy)'|^2+[k^2-|(\log h)'|^2]|hy|^2\big)dr .
\]
For $h=r^{1-s}$, the right-hand side is at least $c_sG^2$, and the imaginary part of the integral on the left-hand side is
bounded by $C_sG^2$. Therefore,
\[
 \nu G^2\lesssim FM+|l\Im\lambda|M^2,\qquad
 L(H^2+a_-M^2)\lesssim FM+\nu G^2+La_+M^2 .
\]
Let $\vartheta=\sqrt{\nu L}$. By the Cauchy--Schwarz inequality,
$NM^2\le\|ry\|_m\|Ny/r\|_m\le HG$, and therefore
\[
 La_+M^2\le C_0\vartheta HG/N
       \le \eta LH^2+C_{C_0,\eta}\nu G^2 .
\]
Taking $\eta$ small in the second inequality and adding a large multiple of the first, we obtain
\[
 \nu G^2+L(H^2+a_- M^2)\le C_{s,C_0}
   (FM+\epsilon\vartheta M^2),\qquad
 \vartheta NM^2\le\tfrac12(\nu G^2+LH^2).
\]
Taking $\epsilon$ small depending on $s$ and $C_0$, we get
\[
 \nu G^2+LH^2+La_-M^2\lesssim FM,\qquad
 (N\vartheta+La_-)M\lesssim F .
\]

\emph{Step 2. The potential term.} We take the imaginary part of the inner product with $(a-r^2)y$, with the sign of $l$. Since
$|(a-r^2)'|+2(1-s)|a-r^2|/r\lesssim r+|a|/r$,
the diffusion terms with derivatives of the weight are at most
$C_s\nu(GH+|a|G^2/N)$, and by Step~1, we have
\[
 L\nu GH\lesssim\vartheta FM\lesssim F^2/N,\qquad
 L\nu |a|G^2/N\lesssim (La_-+C_0\vartheta)FM/N\lesssim F^2 .
\]
Let $P=\|(a-r^2)y\|_m$. Then $L P^2\le FP+C F^2/L$, and therefore $LP\lesssim F$. It follows that
\[
 L\|(\lambda-r^2)y\|_m\le LP+|l\Im\lambda|M\lesssim F,
 \qquad \nu\|Sy\|_m\le F+L\|(\lambda-r^2)y\|_m .
\]

\emph{Step 3. The wall weight.} Let $p<R_0$. We choose a smooth weight
$\omega\asymp_\tau\rho$ by smoothing
$\min(1,\beta[1+\tau R_0(1-r)])$, so that
$|\omega'|\le C\tau R_0\omega$ and $|\omega''|\le C\tau^2R_0^2\omega$. For fixed $\tau>0$ and sufficiently
small $\nu$, these derivatives are supported in $r>7/8$, since
$\beta R_0\ge R_0^{(1+s)/2}$, and we have $|\lambda-r^2|\ge c$ there.
Let $z=\omega y$. Taking the inner product with $z$ times a cutoff supported in $r>3/4$,
we get
\[
 \sqrt{\nu L}\|z'\|_{m,r>7/8}
 \le C\big(\nu\|Sz\|_m+L\|(\lambda-r^2)z\|_m\big).
\]
By the bounds for the derivatives of $\omega$, we have
\[
 \nu\|[S,\omega]y\|_m\le C\tau\bigl(\nu\|Sz\|_m+L\|(\lambda-r^2)z\|_m\bigr).
\]
Taking $\tau$ small enough, we obtain the estimate for $z$.

\emph{Step 4. Conclusion.} We use the identity of Step~1 with $h=\kappa r^{-s}$, for which $(\log h)'=(\gamma-s)/r$ and $|(\log h)'|\le s/r$. This gives
\[
 \|\kappa^2D_k y\|_s^2\lesssim_s
\|\rho r\kappa Sy\|_s\|\kappa^3y/(r\rho)\|_s .
\]
Since $\rho\ge\min(1,p(1-r))$ and $\rho=1$ on $r<1/2$, by Hardy's inequality at the wall,
the last factor is at most $C\|\kappa^2D_k y\|_s$. This proves \eqref{engout:center-scalar}.
\end{proof}

For the coupled problem, let $W=T\Phi$, and define the tangential variable $\Omega$ by
\begin{align*}
 V_\theta&=-n\Phi'/\kappa^2+lr\Omega, & V_3&=-lr\Phi'/\kappa^2-n\Omega,
 & U&=W-2nl\Omega .
\end{align*}
Let $H=(p+R_0)^{-1}$ and
\[
 e_a=R_0^{1+s/2}N^{1-s/2},\quad
 \xi=1+[(1+N)(Lr+(|\lambda|^{1/2}+t_0^{1/4})/r)]^{-\sigma},
 \qquad 0<\sigma<1-s .
\]
We measure a pair $(\Phi,\Omega)$ by
\begin{align*}
 E_a(\Phi,\Omega)
   & = \|\rho W'\|_s+\|kW\|_s+e_a\|\xi D_k\Phi\|_0\\
   &\quad +L\|\rho r\kappa S\Omega\|_s+L\|\kappa^2 D_k\Omega\|_s .
\end{align*}

With respect to $r\,dr$, we have $T^*=S+4N^2L^2/\kappa^4$. The auxiliary equations are
\begin{align*}
 -\nu(2\Delta_{N,l}U-T^*W)+AU&=G_1, &
 -\nu TU+AW+4in^2l\Phi/\kappa^2&=G_2 .
\end{align*}
For a physical force $F$, the two source terms are $G_1=-g-2nl\chi$ and $G_2=-g$, where
\begin{align*}
 F_1 &= nF_\theta+lrF_3, &
 \chi &= (lrF_\theta-nF_3)/\kappa^2,\\
 g &= F_1'+(1-2\gamma)F_1/r-i\kappa^2F_r/r .
\end{align*}

\begin{lemma}[Energy for the coupled axial equations]\label{rw10:axenergy}
Suppose that $N\ge1$ and $U(1)=W(1)=\Phi(1)=0$.
Let $d=\|(G_1/r,G_2/r)\|_0$, $M=\|(rU,rW)\|_0$,
$M_U=\|rU\|_0$, $N_U=\|D_k U\|_0$, $N_W=\|D_kW\|_0$ and
$E=\|D_k\Phi/\kappa\|_0^2$. Then
\begin{equation}\label{engout:center-strongbase}
 L(M+N\sqrt E)+\sqrt{\nu L}(N_U+N_W)\lesssim_{C_0}d .
\end{equation}
\end{lemma}
\begin{proof}
\emph{Step 1. The first inner products.} We first assume that $\Im\lambda=0$. By $\Phi(1)=0$, integrating by parts, we have
\[
 (W,\Phi/\kappa^2)_0
 =\int_0^1\!\left[(r\kappa^{-2}\Phi')'\bar\Phi
            - k^2|\Phi|^2r\kappa^{-2}\right]dr=-E .
\]
Let $C=(TU,W)_0$. By $T=\Delta_{N,l}-2\gamma r^{-1}\partial_r$, we have
\[
 |C|\le N_UN_W+2\|U'\|_0\|W/r\|_0\le3N_UN_W .
\]
Taking the inner product of the first equation with $U$ and of the second with $W$ and adding them, we get
\begin{align*}
 2\nu N_U^2+\nu(\bar C-C)
    +il\{a\|(U,W)\|_0^2-M^2-4N^2E\}
    &=(G_1,U)_0+(G_2,W)_0 .
\end{align*}
The modulus of the right-hand side is at most $dM$. Taking the real and imaginary parts, with $a_+=\max(a,0)$, we obtain
\begin{align*}
 2\nu N_U^2&\le dM,\\
 L(M^2+4N^2E)&\le dM+6\nu N_UN_W+L a_+\|(U,W)\|_0^2 .
\end{align*}
Since $N\|(U,W)\|_0^2\le M(N_U+N_W)$ and $La_+\le C_0\sqrt{\nu L}$, by Young's inequality, we get
\[
 L(M^2+N^2E)\le C_1\{dM+\nu(N_U^2+N_W^2)\},\qquad C_1=C_1(C_0).
\]

\emph{Step 2. The bound for $N_W$.} We take the inner product of the first equation with $W$ and of the second with $U$. Since $A$ is purely imaginary, the real part of $(AU,W)_0+(AW,U)_0$ is zero. We also have
\[
 -\Re(T^*W,W)_0
  =N_W^2-\int_0^1\frac{2N^2L^2}{\kappa^4}|W|^2r\,dr
  \ge \tfrac12N_W^2 ,
\]
by $2N^2L^2/\kappa^4\le k^2/2$. The curvature term is bounded by
$N^2 |(\Phi/\kappa^2,U)_0|\le\|\Phi/r\|_0 M_U\le\sqrt E\,M_U$, and
the remaining viscous terms, as for $C$, by $2\nu N_U N_W$ and $3\nu N_U^2$. Therefore,
\[
 \tfrac12\nu N_W^2\le dM+2\nu N_U N_W+3\nu N_U^2+4L\sqrt E\,M_U .
\]
For every $\eta>0$, we have $4L\sqrt E\,M_U\le\eta LN^2E+4\eta^{-1}LM_U^2/N^2$. Taking $\eta C_1\le1/8$ and using $2N_U N_W\le N_W^2/8+8N_U^2$ and $2\nu N_U^2\le dM$, we obtain
\[
 \nu(N_U^2+N_W^2)\lesssim_{C_0}dM+LM_U^2/N^2 .
\]

\emph{Step 3. The bound for $M_U$.} Taking the imaginary part of the inner product of the first equation with $U$ and using $N\|U\|_0^2\le M_U N_U$, we get
\[
 LM_U^2\le dM+3\nu N_UN_W+La_+\|U\|_0^2,\qquad
 La_+\|U\|_0^2\le\tfrac14LM_U^2+C_{C_0}\nu N_U^2 .
\]
By the bound for $N_W$ and $\sqrt\nu N_U\le\sqrt{dM}$, we have
\[
 LM_U^2\lesssim_{C_0}dM+\sqrt{dM}\,\sqrt L\,M_U/N
 \quad\Longrightarrow\quad LM_U^2\lesssim_{C_0}dM .
\]
Substituting this into the previous inequalities, we obtain
$LM^2+LN^2E+\nu(N_U^2+N_W^2)\lesssim_{C_0}dM$. If $M>0$, we get $LM\lesssim d$, and \eqref{engout:center-strongbase} follows. If $M=0$, all terms vanish.

\emph{Step 4. Complex $\lambda$.} We write $il(\lambda-r^2)=il(\Re\lambda-r^2)-l\Im\lambda$ and move $l\Im\lambda\,(U,W)$ to the right-hand side. This increases $d$ by at most
\[
 |l\Im\lambda|\|(U,W)/r\|_0
   \le \epsilon\sqrt{\nu L}(N_U+N_W)/N .
\]
Taking $\epsilon$ small enough so that $C_{C_0}\epsilon\le1/2$, we obtain \eqref{engout:center-strongbase} for complex $\lambda$.
\end{proof}

\subsection{The outer wall and exterior spectrum}
\label{engout:wall}
Let
\[
 \delta=(\nu/L)^{1/3},\quad a\ge1-\delta,\quad
 |l\Im\lambda|\le\epsilon\sqrt{\nu L},\quad
 q=\delta+(a-1)_+,\quad h=(p+\sqrt{Lq/\nu})^{-1}.
\]

\begin{lemma}[Mass near an outer critical circle]\label{detail:wall-phase-mass}
Let $a\ge1-\delta$, $q=\delta+(a-1)_+$ and $\nu=L\delta^3$.
For $t=s$ or $t=s-1$ and $k^2=N^2/r^2+L^2$ with $N\ge1$, every $y$ with $y(1)=0$
and finite $D=\|D_k y\|_t$ satisfies, with $M=\|y\|_t$,
\[
 LqM^2\le C_s\left(L\left|\int_0^1(a-r^2)|y|^2r^{1-2t}\,dr\right|
                   +\nu D^2\right).
\]
\end{lemma}
\begin{proof}
If $a-1\ge\delta$, then $a-r^2\ge a-1\ge q/2$ on the whole interval, and the inequality follows.
Let $a-1<\delta$, so that $\delta\le q\le2\delta$.
If $\delta<1/6$, let $I=\{1-r\le3\delta\}$. By $y(1)=0$ and
$r^{1-2t}\asymp1$ on $I$, we have
\[
 \|y\|_{t,I}^2\lesssim_s
 \int_0^{3\delta} \WallDistance\int_{1-\WallDistance}^1 |y'(u)|^2\,du\,d\WallDistance
 \lesssim_s \delta^2D^2 .
\]
On $I^c$, we have $a-r^2=(a-1)+(1-r)(1+r)\ge2\delta$,
while $|a-r^2|\le7\delta$ on $I$. Therefore,
\begin{align*}
 LqM^2
 &\le L\int_0^1(a-r^2)|y|^2r^{1-2t}\,dr+C L\delta\|y\|_{t,I}^2\\
 &\le L\left|\int_0^1(a-r^2)|y|^2r^{1-2t}\,dr\right|+C_s\nu D^2 .
\end{align*}
If $\delta\ge1/6$, we use instead
$Lq\le 2\nu/\delta^2\le72\nu$ and $M\le D$.
\end{proof}

\begin{lemma}[Dirichlet gradient and wall derivative]\label{rw10:walldir}
Let $(K,t)=(T,s)$ for $N\ge1$, or
$(K,t)=(\Delta_{1,l},s-1)$ with $N=1$ for the axisymmetric poloidal
variable. Suppose that $K\psi=y$, $(A-\nu K)y=g_1'+g_2+f$ and
$y(1)=\psi(1)=0$, and let $G=\|(g_1,g_2/k)\|_t$. Then
\begin{align}
 \nu\big(\|D_ky\|_t+h^{-1}\|y\|_t\big)
 &\le C_s(G+h\|f\|_t),\label{engout:wall-dir}\\
 \nu h^{-3/2}|\psi'(1)|
 &\le C_s(G+\sqrt{h/p}\|f\|_t).\label{engout:wall-slope}
\end{align}
\end{lemma}
\begin{proof}
\emph{Step 1. Proof of \eqref{engout:wall-dir}.} For $K=T$, the real part of the Dirichlet form is
\[
 \|y'+(\gamma-s)y/r\|_s^2+L^2\|y\|_s^2+
 \int[N^2-(\gamma-s)^2]|y/r|^2r^{1-2s}dr .
\]
For $K=\Delta_{1,l}$, we conjugate with $r^{-t}$, and the coefficient of $|y/r|^2$
is $1-t^2$. In each case, the real part is at least
$c_s D^2$ for $D=\|D_k y\|_t$, and the imaginary part is bounded by
$C_sD^2$. Let $M=\|y\|_t$ and $P=GD+\|f\|_t M$. Taking the real part, we have
$c_s\nu D^2\le C_sP+|l\Im\lambda|M^2$, and
taking the imaginary part with the sign of $l$, we get
\[
 L\left|\int_0^1(a-r^2)|y|^2r^{1-2t}\,dr\right|
 \le C_s(P+\nu D^2).
\]
By Lemma~\ref{detail:wall-phase-mass}, $LqM^2\lesssim_s P+\nu D^2$.
Since $|l\Im\lambda|/(Lq)\le\epsilon\sqrt\delta$, taking $\epsilon$ small enough, we obtain
\[
 \nu D^2+LqM^2\lesssim_s P .
\]
By $pM\le\sqrt2 D$ and $h^{-2}\le2p^2+2Lq/\nu$, we have
\[
 \nu(D+h^{-1}M)^2\lesssim_s P
 \le (G+h\|f\|_t)(D+h^{-1}M).
\]
This gives \eqref{engout:wall-dir}.

\emph{Step 2. The slope for the source $f$.} Let $K^{*,t}Z=0$ with $Z(1)=1$. By Green's identity, $\psi'(1)=(y,Z)_t$. We subtract from $Z$ a lift of its boundary value supported in
a layer of width $c/p$, and take the inner product of the adjoint equation with the remainder. By the coercivity, we get
$\|D_k Z\|_t\lesssim\sqrt p$ and $\|Z\|_t\lesssim p^{-1/2}$,
and, by the one-dimensional interpolation on the outer annulus,
$\|Z\|_{L^\infty(1/2,1)}\lesssim1$. For the solution with the source $f$ alone, by the Cauchy--Schwarz inequality and \eqref{engout:wall-dir}, we have
\[
 |(y,Z)_t|\le M\|Z\|_t\lesssim h^2 p^{-1/2}\|f\|_t/\nu .
\]

\emph{Step 3. The slope for divergence sources.} Let $f=0$. If $ph\ge1/4$, we have $|(y,Z)_t|\le Chp^{-1/2}G/\nu\lesssim h^{3/2}G/\nu$. Let $ph<1/4$. Then
$h\asymp\sqrt{\nu/(Lq)}\lesssim q$, and $h\asymp\delta$
if $a-1\le\delta$. Let $\WallDistance=1-r$, and let $\eta=0$ for $\WallDistance<Ch$
and $\eta=1$ for $\WallDistance>2Ch$, where $C$ is a sufficiently large fixed
constant. On the support of $\eta$, we have $|A|\gtrsim L(q+\WallDistance)$.
By $y(1)=0$, we have $|y(1-\WallDistance)|\lesssim\sqrt{\WallDistance}D$, so that the contribution of $1-\eta$ to $(y,Z)_t$ is at most $Ch^{3/2}D$.
For the rest, we take the inner product of $Ay$ with $z=\eta Z/\bar A$. By \eqref{engout:wall-dir} and the weak
equation, $|(Ay,z)_t|\lesssim_s G\|D_kz\|_t$. Differentiating $z$, we get
\[
 \|D_k z\|_t\lesssim_s L^{-1}
 \left(\frac{\sqrt p}{q}+\frac1{q\sqrt h}+\frac1{q^{3/2}}\right)
 \lesssim_s h^{3/2}/\nu .
\]
Here the last term uses $\int_0^1(q+\WallDistance)^{-4}d\WallDistance\le(3q^3)^{-1}$ on the
outer annulus and the $L^2_t$ bound for $Z$ on the inner disk.
This proves \eqref{engout:wall-slope} for smooth modes regular at the axis, and by density in the form space, for divergence sources.
\end{proof}

\begin{lemma}[Scalar no-slip correction in the wall and exterior ranges]\label{rw10:wallnoslip}
Let the operators, data and parameters be as in Lemma~\ref{rw10:walldir}, with the clamped conditions on $\psi$ in place of the Dirichlet condition on $y$. Then
\begin{equation}\label{engout:wall-noslip}
 \nu\|D_k y\|_t+\nu h^{-1/2}|y(1)|
 \le C_s(G+\sqrt{h/p}\|f\|_t)
 \qquad (\psi(1)=\psi'(1)=0).
\end{equation}
\end{lemma}
\begin{proof}
\emph{Step 1. The homogeneous solution.} Let $(A-\nu K)y_b=0$, $y_b(1)=1$, $K\psi_b=y_b$ and $\psi_b(1)=0$.
We lift the wall value by $u_h(r)=\zeta((1-r)/h)$, where $\zeta(0)=1$
and $\zeta$ vanishes outside a fixed short interval $[0,c]$.
On the support of $u_h$, we have $r\asymp1$, $k\lesssim p$ and
$|A|\lesssim L(q+h)$. By
$ph\le1$, $Lqh^2\le\nu$ and $Lh^3\le\nu$, we get
\begin{align*}
 |(A-\nu K)u_h|
 &\lesssim L(q+h)+\nu(h^{-2}+h^{-1}+p^2)\lesssim\nu h^{-2},\\
 \|(A-\nu K)u_h\|_t&\lesssim\nu h^{-3/2}.
\end{align*}
Applying \eqref{engout:wall-dir} to $y_b-u_h$ with the source
$-(A-\nu K)u_h$ and using
$\|D_ku_h\|_t+h^{-1}\|u_h\|_t\lesssim h^{-1/2}$, we obtain
\[
 \|D_ky_b\|_t+h^{-1}\|y_b\|_t
 \lesssim h^{-1/2}+(h/\nu)\|(A-\nu K)u_h\|_t\lesssim h^{-1/2}.
\]

\emph{Step 2. The lower bound for the slope.} Take $z=il(\lambda-1)$ in \eqref{engwo:mass}. Then $\Re z\ge-\epsilon\sqrt{\nu L}$. Since
\[
 \delta+|\lambda-1|\asymp q,\qquad
 A_z\asymp p+\delta^{-1}+\sqrt{L|\lambda-1|/\nu}\asymp h^{-1},
\]
we have $|\psi_b'(1)|\gtrsim h$ for both choices of $K$. For $T$, this bound also follows from
\href{https://arxiv.org/pdf/1910.14245\#page=41}{Proposition~5.1 in the arXiv version} of~\cite{CWZpipe}, if the strip is narrowed for the fixed axial period.
For $\Delta_{1,l}$, the bound on the real axis in
\href{https://arxiv.org/pdf/1910.14245\#page=61}{Proposition~7.2 in the arXiv version} of~\cite{CWZpipe}
also extends to the strip. Indeed, let $(y_{b,0},\psi_{b,0})$ be the solution at $\lambda=a$. Then $y_b-y_{b,0}$ has zero wall data
and satisfies $(A-\nu K)(y_b-y_{b,0})=l\Im\lambda\,y_{b,0}$. By \eqref{engout:wall-slope} and
$\|y_{b,0}\|_t\lesssim\sqrt h$, we have
\[
 \frac{|\psi_b'(1)-\psi_{b,0}'(1)|}{h}
 \lesssim_s\frac{h|l\Im\lambda|}{\nu\sqrt p}\|y_{b,0}\|_t
 \lesssim_s\frac{\epsilon}{\sqrt p}\left(\frac h\delta\right)^{3/2}
 \lesssim_s\epsilon ,
\]
uniformly as $a\to+\infty$.

\emph{Step 3. The correction.} For either operator, let $c=-\psi_D'(1)/\psi_b'(1)$, $y=y_D+cy_b$ and $\psi=\psi_D+c\psi_b$, where $(y_D,\psi_D)$ is the Dirichlet solution. Since $y_D(1)=0$ and $y_b(1)=1$, we have $y(1)=c$ and $\psi'(1)=0$. Therefore,
\begin{align*}
 \nu\|D_ky\|_t+\nu h^{-1/2}|y(1)|
 &\le \nu\|D_ky_D\|_t+
      \nu\frac{|\psi_D'(1)|}{|\psi_b'(1)|}\big(\|D_ky_b\|_t+h^{-1/2}\big)\\
 &\lesssim\nu\|D_ky_D\|_t+\nu h^{-3/2}|\psi_D'(1)|
 \lesssim G+\sqrt{h/p}\|f\|_t .
\end{align*}
Here we used $h\|f\|_t\le\sqrt{h/p}\|f\|_t$, which holds by $ph\le1$.
\end{proof}

In the second case, $y=W/r$, $\psi=\Phi/r$, and the
poloidal source is $-lF_3'+il^2 F_r$, whose weak norm is at most
$CL\|r(F_3,F_r)\|_s$.

\begin{lemma}[Coercivity of the inviscid exterior operator]\label{rw10:picone}
Fix $n\ge1$, let $c_n=4n^2/\kappa^2$ and $dm=r\kappa^{-2}\,dr$, and let $a_0\ge1$. Every $v$ in the zero-Dirichlet form domain satisfies
\begin{equation}\label{engout:picone}
 \int\left(|v'|^2+k^2|v|^2-\frac{c_n|v|^2}{a_0-r^2}\right)dm
 \ge\frac12\int (|v'|^2+k^2|v|^2)dm .
\end{equation}
\end{lemma}
\begin{proof}
Let $q=1-r^2$, $g=r^n$ and $f_0=qg$. By $T=\partial_r^2+b_T\partial_r-k^2$ with $b_T=(1-2\gamma)/r$, $Tf_0$ is the sum of the three terms
\begin{align*}
 qTg&=-L^2(1+2n/\kappa^2)qg,\\
 2q'g'&=-4ng,\qquad (q''+b_T q')g=-4(1-\gamma)g=-c_n g .
\end{align*}
Therefore, we have
\[
 \frac{-Tf_0}{f_0}=L^2(1+2n/\kappa^2)+\frac{4n+c_n}{1-r^2}
 \ge\frac{2c_n}{1-r^2}\qquad (4n\ge c_n).
\]
For $v=f_0w$ compactly supported in $(0,1)$, integrating the term $f_0 f_0'(|w|^2)'$ by parts in $dm$, we get
\[
 \int |D_kv|^2\,dm
 =\int f_0^2|w'|^2\,dm+\int\frac{-Tf_0}{f_0}|v|^2\,dm
 \ge 2\int\frac{c_n}{1-r^2}|v|^2\,dm .
\]
By approximation in the form norm and Fatou's lemma for the potential, this holds on the form domain. Since $a_0-r^2\ge1-r^2$, we obtain \eqref{engout:picone}.
\end{proof}

\subsection{Velocity and pressure on the left tails}
\label{engout:leftgraph}

Assume either of the spectral conditions in Lemma~\ref{rw10:tailenergy}. The physical forcing norm $\|F\|_Y$ is the square root of the sum of the squared norms of $r^{-s}(1,Lr,\partial_\theta)F_h$ and $Lr^{1-s}F_3$ in the measure of the disk, where $\partial_\theta$ acts on Cartesian components.

\begin{lemma}[Dirichlet slope and normalized wall layer on a left tail]\label{det:tailslope}
Assume either case of Lemma~\ref{rw10:tailenergy}. For the two choices of $(K,t)$ in Section~\ref{engout:wall}, let
\[
 d=|1-\lambda|,\qquad h_I=(p^2+Ld/\nu)^{-1/2},\qquad
 G=\|(g_1,g_2/k)\|_t .
\]
Let $(A-\nu K)y_D=g_1'+g_2$ and $(A-\nu K)y_b=0$ with $y_D(1)=0$ and $y_b(1)=1$, and let $K\psi_j=y_j$, $\psi_j(1)=0$, where $\psi_j$ is regular at the axis, for $j=D,b$. Then
\begin{align*}
 \nu\|D_k y_D\|_t+\nu h_I^{-3/2}|\psi_D'(1)|&\lesssim G,\\
 \|D_k y_b\|_t&\lesssim h_I^{-1/2},\qquad |\psi_b'(1)|\gtrsim h_I.
\end{align*}
\end{lemma}
\begin{proof}
\emph{Step 1. The gradient of $y_D$.} Since $y_D(1)=0$, taking the real part, we have
$\nu\|D_k y_D\|_t\lesssim G$ in the case \eqref{engout:highleft}. In the case \eqref{engout:lowleft},
$\operatorname{sgn}(l)\Im A=-L(b+r^2)$. Subtracting a small fixed multiple
$\eta$ of the signed imaginary part from the real part gives
\[
 (c_s-C_s\eta)\nu\|D_k y_D\|_t^2
 +(\eta-2\epsilon)Lb\|y_D\|_t^2
 \lesssim G\|D_k y_D\|_t ,
\]
where $|\Im\lambda|\le2\epsilon b$. We choose $\eta$ first and then $\epsilon$.

\emph{Step 2. The wall representer.} Let $Z$ be the function used in the proof of \eqref{engout:wall-slope}.
We claim that, for $0<z<1/2$,
\[
 \|Z\|_{t,r<1-z}\lesssim p^{-1/2}e^{-cpz},\qquad
 \|D_kZ\|_{t,r<1/2}\lesssim C_s p^C e^{-cp}.
\]
Indeed, with respect to the self-adjoint measures, the harmonic functions of
$T$ and $\Delta_{1,l}$ with unit wall value are
$r I'_N(Lr)/I'_N(L)$ and $I_1(Lr)/I_1(L)$, respectively, and
the adjoint functions in the $t$ measure include the factors
$(N^2+L^2)r^{2s}/\kappa^2$ and $r^{2t}$.
On $r>1/2$, the coefficient of order zero is at least $cp^2$, and the
first-order coefficient is bounded. By comparison on $[1/4,1]$ with exponentials from both ends and the monotonicity
of the power series with positive coefficients, we get the bound $Ce^{-cp(1-r)}$.
On $r<1/2$, the power series is at most $(2r)^N$ times its value at
$1/2$ (with $N=1$ in the second case), and by the radial equation, its derivative on a smaller
interval satisfies the corresponding bound with a polynomial factor in
$p$. The products with
$r^{2t}$ belong to the form space, since $1+t>0$ in the second case.

\emph{Step 3. The slope of $\psi_D$.} We prove that
\[
 \nu h_I^{-3/2}|(y_D,Z)_t|\lesssim G.
\]
Let $h=h_I$. If $ph\ge1/4$, we have
\[
 |(y_D,Z)_t|\le\|y_D\|_t\|Z\|_t
       \lesssim p^{-3/2}G/\nu\lesssim h^{3/2}G/\nu .
\]
Let $ph<1/4$. Then $Ld=(1-p^2h^2)\nu h^{-2}\asymp\nu h^{-2}$, and by $y_D(1)=0$ and $|Z|\lesssim1$ on the outer annulus, we have
\[
 \left|\int_{1-Ch}^1 y_D\bar Z\,r^{1-2t}dr\right|
 \lesssim\int_0^{Ch}\sqrt \WallDistance\,\|y_D'\|_{t}\,d\WallDistance
 \lesssim h^{3/2}\|D_k y_D\|_t .
\] In the case \eqref{engout:lowleft}, we divide the remaining
part of $Z$ by $\bar A$. The $D_k$ norm of this function in the outer half is
$O((L d\sqrt{h_I})^{-1})$, since $d\asymp1+b$. In the inner half,
the ratio $(1+b)/b\le1+L^2$ and the derivatives of the reciprocal
give only polynomial factors in $p$, which are bounded by means of the factor $e^{-cp}$ in the bounds for $Z$.
The same proof holds for $d\ge2$ in the case \eqref{engout:highleft}, since the distance
from $\lambda$ to $[0,1]$ is then at least $d/2$.
For $d<2$ in this case, we divide only in $1-r<c\min(d,1)$,
where $|A|\gtrsim Ld$. Here $p d\gtrsim1$. Indeed, if $\mu\ge1/2$, we
use $Ld\gg\nu p^2\ge\mu$ and $p\ge L$, and if $\mu<1/2$, we have
$d\ge3/4$. In particular, $h_I\lesssim d$, and the function
$z$ obtained in this way satisfies
\[
 \|D_kz\|_t\lesssim (\sqrt p+h_I^{-1/2}+p^{-1/2}/d)/(Ld)
 \lesssim h_I^{3/2}/\nu .
\]
The remaining inner part of $(y_D,Z)_t$ is bounded by
$C G(\nu p^{3/2})^{-1}\exp[-cp\min(d,1)]$. To compare it with $G h^{3/2}/\nu$ for $d<2$, let $v=pd$. By $\nu p^3/L\ge\mu$, we have
\[
 (ph)^{-2}=1+\frac{v}{\nu p^3/L}\le
 \begin{cases}
  1+2v,&\mu\ge1/2,\\
  1+C v^2,&\mu<1/2 .
 \end{cases}
\]
Here, in the second line, $a\le\mu^2$ gives $d\ge3/4$ and $1/\mu\le L/4\le p/4$. Therefore,
\[
(ph)^{-3/2}e^{-cp\min(d,1)}\lesssim (1+v)^{3/2}e^{-cv/2}\lesssim1 .
\]
Since $z$ vanishes at the wall, by the weak equation, we obtain
\[
 |(Ay_D,z)_t|\lesssim
    (G+\nu\|D_k y_D\|_t)\|D_kz\|_t\lesssim h^{3/2}G/\nu .
\]

\emph{Step 4. The homogeneous solution.} We first verify that $Lh_I^3\lesssim\nu$. In the case \eqref{engout:lowleft}, $d\gtrsim1$ gives $L h_I^2\lesssim\nu$. In the case \eqref{engout:highleft}, by $p\ge L$, $\nu L^3\ge4$ and $d\ge(1-\mu^2)_+$, we have
\[
 (\nu L/h_I)^2=\nu^2L^2p^2+\nu L^3d
   \ge\mu^2+4(1-\mu^2)_+\ge1,\qquad
 L h_I^3/\nu=(Lh_I)^2\frac{h_I}{\nu L}\le1 .
\]
Let $u=\zeta((1-r)/h_I)$ be the unit lift of Lemma~\ref{rw10:wallnoslip}.
On its support $|A|\lesssim L(d+h_I)\lesssim\nu h_I^{-2}$.
For any $z$ with $z(1)=0$, integration from the wall gives
\[
 |((A-\nu K)u,z)_t|
 \lesssim\nu h_I^{-3/2}\|z\|_{t,1-r<ch_I}
 \lesssim\nu h_I^{-1/2}\|D_k z\|_t .
\]
Applying the real and signed imaginary part estimates of Step~1 to
$y_b-u$, we get $\|D_k(y_b-u)\|_t+\|D_ku\|_t\lesssim h_I^{-1/2}$.
By \eqref{engout:momentidentity}, we get
$|\psi_b'(1)|\gtrsim h_I$. This completes the proof of the lemma.
\end{proof}

\begin{lemma}[Clamped scalar estimate on the left tails]\label{rw10:tailscalar}
For the two choices of $(K,t)$ in Section~\ref{engout:wall}, let
$d=|1-\lambda|$, $h_I=(p^2+Ld/\nu)^{-1/2}$ and $G=\|(g_1,g_2/k)\|_t$.
If $(A-\nu K)y=g_1'+g_2$ and $K\psi=y$, then
\begin{equation}\label{engout:Iscalar}
 \nu\|D_k y\|_t+L\|r\psi\|_t\lesssim G,
 \qquad \psi(1)=\psi'(1)=0 .
\end{equation}
\end{lemma}
\begin{proof}
\emph{Step 1. The gradient.} Let $c=-\psi_D'(1)/\psi_b'(1)$, $y=y_D+cy_b$ and $\psi=\psi_D+c\psi_b$. By Lemma~\ref{det:tailslope}, we have
\[
 |c|\lesssim h_I^{1/2}G/\nu,\qquad
 \psi'(1)=0,\qquad
 \nu\|D_k y\|_t\le \nu\|D_k y_D\|_t+
       \nu |c|\|D_k y_b\|_t\lesssim G .
\]

\emph{Step 2. The bound for $r\psi$: the case \eqref{engout:highleft} with $a\ge-1$.} In this case, $d\lesssim1$ and $h_I^{-1}\lesssim p^2$.
We subtract from $y_b$ a fixed outer cutoff times $e^{-\omega(1-r)}$,
where $\omega^2=N^2+L^2+A(1)/\nu$ and
$\Re\omega\asymp h_I^{-1}$. On the fixed outer collar, we write $K=\partial_r^2+b_K\partial_r-k^2$ with $k^2(1)=N^2+L^2$, where $N=1$ in the second case. For $\WallDistance=1-r$, we have
\[
 (A-\nu K)e^{-\omega \WallDistance}
  =\big(A(r)-A(1)+\nu[k^2(r)-k^2(1)]-\nu b_K(r)\omega\big)e^{-\omega \WallDistance}.
\]
Here $|A(r)-A(1)|\le2L\WallDistance$ and $|k^2(r)-k^2(1)|\lesssim p^2 \WallDistance$. The terms with derivatives of the cutoff are supported away from the wall, and their $L_t^2$ norm is at most $C\nu h_I^{-1/2}$. Therefore, the residual $E_b$ satisfies
\[
 \|E_b\|_t\lesssim \nu h_I^{-1/2}+(\nu p^2+L)h_I^{3/2}.
\]
The $L^2_t$ operator norm of the Dirichlet inverse is at most $C/(\nu p^2)$. Since $h_I^{-1}\lesssim p^2$ and $Lh_I/(\nu p^2)\le1$, we get
\[
 \|y_b\|_t\lesssim \sqrt{h_I}+(\nu p^2)^{-1}\|E_b\|_t\lesssim\sqrt{h_I}.
\] Taking the imaginary part of the inner product with $y_D$,
we obtain
$\|r y_D\|_t\lesssim [\mu/(\nu p)+(\nu L)^{-1/2}]G\lesssim LG$.
Since $K(r\psi_D)=r y_D+O(D_k\psi_D)$,
by the Dirichlet elliptic estimate, we have
$L\|r\psi_D\|_t\lesssim Lp^{-2}\|r y_D\|_t+Lp^{-3}\|y_D\|_t
\lesssim G$, where the second term uses $\nu p^3\ge4$ and $L\le p$.
For $K\psi_b=y_b$, we have $\|r\psi_b\|_t\le\|\psi_b\|_t\lesssim p^{-2}\|y_b\|_t$. By the bound for $c$, we get
\[
 L|c|\,\|r\psi_b\|_t\lesssim (G\sqrt{h_I}/\nu)(L\sqrt{h_I}/p^2)
  = G Lh_I/(\nu p^2)\le G .
\]

\emph{Step 3. The bound for $r\psi$: the other cases.} In the case \eqref{engout:lowleft}, and in the case \eqref{engout:highleft} with $a<-1$, let
$b=-a$, so that $L\sqrt b\ge1$.
For $K=T$, put $w=r^2$ and $\alpha=\gamma+1-s$. Completing the square gives
\begin{align*}
 -\Re(T\psi,w\psi)_s
 &=\|\psi'+\alpha\psi/r\|_{s-1}^2
 +\int_0^1(k^2-\alpha^2/r^2)|\psi|^2r^{3-2s}\,dr,\\
 \frac{\alpha^2}{\kappa^2}
 &\le (1-\gamma)(\gamma+1/2)^2\le\tfrac12 .
\end{align*}
For $K=\Delta_{1,l}$, put $w=r^2+4/L^2$ and
$Q_j=-\Re(K\psi,\psi)_j$. Then
\begin{align*}
 -\Re(K\psi,w\psi)_{s-1}&=Q_{s-2}+4L^{-2}Q_{s-1},\\
 Q_j&=\|\psi'-j\psi/r\|_j^2+(1-j^2)\|\psi/r\|_j^2+L^2\|\psi\|_j^2 .
\end{align*}
The negative term of $Q_{s-2}$ costs at most
$\tfrac54\|\psi\|_{s-1}^2$, which is absorbed by $2L^{-2}Q_{s-1}$.
In both cases put $S_w=\|\sqrt w\,D_k\psi\|_t$ and $z=w\psi/\bar A$.
Since $b\ge L^{-2}$,
\[
 \frac{\sqrt w}{|A|}\lesssim\frac{r+1/L}{L(b+r^2)}
 \lesssim\frac1{L\sqrt b},\qquad
 \frac{|w'|}{w}+\frac{|A'|}{|A|}\le\frac4r\le4k .
\]
Thus $\|D_kz\|_t\lesssim S_w/(L\sqrt b)$. Since $z(1)=0$, the weak equation gives
\[
 S_w^2\lesssim -\Re(K\psi,w\psi)_t
     =-\Re(Ay,z)_t
     \lesssim (G+\nu\|D_k y\|_t)\|D_kz\|_t
     \lesssim G S_w/(L\sqrt b).
\]
Since $k\ge L$ and $L\sqrt b\ge1$, we get $L\|r\psi\|_t\le S_w\lesssim G$.
\end{proof}

\begin{lemma}[Tangential resolvent on the left tails]\label{rw10:tailtang}
For the tangential equation, let $z=\kappa\Omega$.
Then $-\kappa S\Omega=H z$ with
\[
 H=-\partial_r^2-r^{-1}\partial_r+k^2+
           L^2(2N^2+L^2r^2)/\kappa^4 ,
\]
where the last potential is real and nonnegative. If
$(A+\nu H)z=f$ and $z(1)=0$, then
\begin{equation}\label{engout:Itang}
 \nu\|H z\|_{s-1}+L\|(a-r^2)z\|_{s-1}
 \lesssim_s\|f\|_{s-1}.
\end{equation}
For $N\ge1$, we also have $\|D_kz\|_s\lesssim_s\|Hz\|_{s-1}$. For the axisymmetric swirl, we take $N=1$ and $H=-\Delta_{1,l}$, and in this case \eqref{engout:Itang} holds with either weight $s$ or $s-1$.
\end{lemma}
\begin{proof}
Let $D=\|D_kz\|_t$, $M=\|z\|_t$, $B=\|f\|_t$ and $R=\|rz\|_t$.

\emph{Step 1. The energy in the case \eqref{engout:highleft}.} We take the real and imaginary parts of the inner product
with $z$. The real part of the form of $H$ is at least $c_sD^2$, and its imaginary
part is $O_s(D^2)$. Therefore,
\begin{align*}
 \mu M+\nu L D&\lesssim B,\qquad \nu D^2\lesssim BM,\\
 L R^2&\le La_+M^2+C_s(BM+\nu D^2)
       \lesssim L\mu^2M^2+BM.
\end{align*}
Since $L\mu\ge4$, we get $R\lesssim B$.

\emph{Step 2. Localization.} We choose an inner cutoff supported on $r<2/L$ and equal to one for
$r<1/L$, and cutoffs on the dyadic annuli
$r\asymp r_j$ in the complement, such that the sum of the squares of all cutoffs is
comparable to one. For each cutoff $\chi_j$, including the inner one,
let $z_j=\chi_j z$. Then
\[
 (A+\nu H)z_j=f_j,\qquad
 f_j=\chi_j f-\nu\{2\chi_j'z'+(\chi_j''+r^{-1}\chi_j')z\}.
\]
The derivatives of $\chi_j$ are supported in $r\gtrsim L^{-1}$, where
$|\chi_j'|\lesssim L$ and $|\chi_j''|\lesssim L^2$. By the finite overlap, we have
\[
 \left(\sum_j\|f_j\|_t^2\right)^{1/2}
 \lesssim B+\nu LD+\nu L^2 M\lesssim B .
\]
For the inner cutoff, we move $ilr^2z_{\rm in}$ to the right-hand side. Its
norm is $O(M/L)=O(B)$, since $L\mu\ge4$. Taking the inner product with $z_{\rm in}$, the real part gives
$\nu\|D_kz_{\rm in}\|_t^2\lesssim B\|z_{\rm in}\|_t$, and
the imaginary part gives $L|a|\|z_{\rm in}\|_t\lesssim B$.
Therefore, $L\|(a-r^2)z_{\rm in}\|_t\lesssim B$.

For each outer cutoff, we take the imaginary part of the inner product with
$l(a-r^2)z_j$ in $r\,dr$. In the diffusion form, the potential and the term without a derivative of the
multiplier are real, and the term with the derivative of the
multiplier is at most
$2\nu L\|z_j'\|_0\|rz_j\|_0$.
Let $P_j=L\|(a-r^2)z_j\|_t$. Since $r^{-2t}\asymp r_j^{-2t}$ on
the annulus, summing over $j$, we get
\begin{align*}
 \sum_{j\,{\rm outer}}P_j^2
 &\lesssim B\left(\sum_{j\,{\rm outer}}P_j^2\right)^{1/2}
         +\nu L(D+LM)R\\
 &\lesssim B\left(\sum_{j\,{\rm outer}}P_j^2\right)^{1/2}+B^2 .
\end{align*}
Together with the bound for the inner cutoff, this gives $L\|(a-r^2)z\|_t\lesssim B$.

\emph{Step 3. The case \eqref{engout:lowleft}.} Let $b=-a$ and $P=\|(b+r^2)z\|_t$. Taking the real part and the
imaginary part with the sign of $l$ of the inner product with $z$, we have
\[
 \nu D^2+L(bM^2+R^2)\lesssim BM .
\]
Taking the imaginary part of the inner product with $(b+r^2)z$ and integrating by parts in
$r^{1-2t}dr$, we bound the diffusion terms by $C_s\nu(bD^2+DR)$.
By the previous estimate and $\sqrt{\nu/L}\le2b$, we have
\[
 \nu bD^2+\nu D R
 \lesssim (b+\sqrt{\nu/L})BM\lesssim BP .
\]
Therefore, $L P^2\lesssim BP$ and $LP\lesssim B$.
By $\nu Hz=f-Az$, we obtain \eqref{engout:Itang}, since
the real shift satisfies $|l\Im\lambda|M\le\epsilon\mu M$ in the
case \eqref{engout:highleft} and $|l\Im\lambda|M\le2\epsilon Lb M$ in the case \eqref{engout:lowleft}.

\emph{Step 4. The gradient.} For $N\ge1$, by the real part of the form in $L_s^2$, we have
\[
 \|D_kz\|_s^2\lesssim_s \Re(Hz,z)_s
 \le\|Hz\|_{s-1}\|z/r\|_s\le N^{-1}\|Hz\|_{s-1}\|D_kz\|_s .
\]
\end{proof}

\begin{proposition}[Velocity and pressure estimates on the left tails]\label{rw10:leftphys}
For an arbitrary body force $F$, the no-slip solution of \eqref{engout:vel} in either case of Lemma~\ref{rw10:tailenergy} satisfies
\begin{equation}\label{engout:leftgraph-est}
 L\|r\Phi\|_s+\nu\|\nabla_l^2 V\|_Y+\|\nabla_lP\|_Y
 \le C_{s,\ell_0}\|F\|_Y .
\end{equation}
\end{proposition}
\begin{proof}
\emph{Step 1. The tangential part of the force.} Let $N\ge1$. For the source
coefficients above, let $F_2=g-F_1'$ and
$G_s=\|(F_1,F_2/k,Lr\kappa\chi)\|_s\lesssim\|F\|_Y$ in a fixed
mode. The horizontal Cartesian angular orders differ from $n$ by one, and
$1+|n\pm1|$ and $1+N$ are uniformly comparable. We subtract from $V$
the tangential solution $(0,lr\Omega_F,-n\Omega_F)$ of
$(A-\nu S)\Omega_F=\chi$ with $\Omega_F(1)=0$, and denote the
remainder by $V_{\mathrm{rem}}$. Its tangential force is zero, and its radial weak force
is also bounded by $C G_s$, since the additional source
$2\nu nlT\Omega_F$ has the norm
\[
 \nu N L\|T\Omega_F/k\|_s
 \lesssim \nu L\|r\kappa S\Omega_F\|_s
 \lesssim G_s .
\]
Here the first inequality follows from $T-S=-4\gamma\partial_r/r$ and the
elliptic estimate of Lemma~\ref{rw10:tailtang}.

\emph{Step 2. The energy of the remainder.} Let $F^{V_{\mathrm{rem}}}$ denote the force acting on $V_{\mathrm{rem}}$, and let
$F_1^{V_{\mathrm{rem}}}=nF^{V_{\mathrm{rem}}}_\theta+lrF^{V_{\mathrm{rem}}}_3$. Since
$lrF^{V_{\mathrm{rem}}}_\theta-nF^{V_{\mathrm{rem}}}_3=0$, without the common angular and axial normalization, we have
\begin{align*}
 (F^{V_{\mathrm{rem}}},V_{\mathrm{rem}})
 &=-i\int_0^1 F^{V_{\mathrm{rem}}}_r\bar\Phi\,dr-
       \int_0^1F_1^{V_{\mathrm{rem}}}\bar\Phi'\,\frac{r\,dr}{\kappa^2}\\
 &=\int_0^1 g^{V_{\mathrm{rem}}}\bar\Phi\,\frac{r\,dr}{\kappa^2},\qquad
 g^{V_{\mathrm{rem}}}=(F_1^{V_{\mathrm{rem}}})'+\frac{1-2\gamma}{r}F_1^{V_{\mathrm{rem}}}-\frac{i\kappa^2}{r}F^{V_{\mathrm{rem}}}_r .
\end{align*}
Here the last identity uses $(r\kappa^{-2})'=(1-2\gamma)\kappa^{-2}$, and the boundary terms vanish by the regularity at the axis and $\Phi(1)=0$. We can also use any weak representation $g^{V_{\mathrm{rem}}}=j_1'+j_2$ with $\|(j_1,j_2/k)\|_s\lesssim G_s$. Integrating by parts and using $|1-2\gamma|/r\le k$, we get
\[
 |(F^{V_{\mathrm{rem}}},V_{\mathrm{rem}})|\lesssim G_s\sup_r(r^s/\kappa)\|D_k\Phi/\kappa\|_0
              \le m\|V_{\mathrm{rem}}\|_2,\qquad m=C_s L^{-s}N^{s-1}G_s.
\]
Here the second inequality uses the orthogonality of the two tangential directions and, with $\ScaledRadius=Lr/N$, $\ScaledRadius^s/(1+\ScaledRadius^2)^{1/2}\le1$. Let $\omega=\operatorname{curl}_lV_{\mathrm{rem}}$. Then
\[
 \omega_r=-i\kappa^2\Omega[V_{\mathrm{rem}}]/r,\qquad
 W=lr\omega_\theta-n\omega_3+2nl\Omega[V_{\mathrm{rem}}].
\]
Since $2NLr\le\kappa^2$ and $\kappa\ge1$, we have $|W|/\kappa\le C|\omega|$, and therefore $\|W/\kappa\|_0\lesssim\|\nabla_lV_{\mathrm{rem}}\|_2$.

In the case \eqref{engout:highleft}, we have $\nu\|\nabla_lV_{\mathrm{rem}}\|_2^2\lesssim m\|V_{\mathrm{rem}}\|_2\le m\|\nabla_lV_{\mathrm{rem}}\|_2/L$. In the case \eqref{engout:lowleft}, we have $Lb\|V_{\mathrm{rem}}\|_2^2\lesssim m\|V_{\mathrm{rem}}\|_2$ and $b\ge L^{-2}$. Therefore,
\[
 \begin{array}{ll}
 \text{case \eqref{engout:highleft}}:&
 \nu\|\nabla_lV_{\mathrm{rem}}\|_2\lesssim m/L,\quad
 \|rV_{\mathrm{rem}}\|_2^2\lesssim\mu m\|V_{\mathrm{rem}}\|_2\lesssim m^2,\\[2pt]
 \text{case \eqref{engout:lowleft}}:&
 \|V_{\mathrm{rem}}\|_2\lesssim Lm,\quad
 \nu\|\nabla_lV_{\mathrm{rem}}\|_2^2+L\|rV_{\mathrm{rem}}\|_2^2\lesssim Lm^2 .
 \end{array}
\]
Since $\sqrt{\nu L}\le2/L$ in the second case, we have $\nu\|\nabla_lV_{\mathrm{rem}}\|_2\lesssim m/L$ in both cases. By $\|\Phi\|_0\le\|rV_{\mathrm{rem}}\|_2$, $\|W/\kappa\|_0\lesssim\|\nabla_l V_{\mathrm{rem}}\|_2$ and
$\sup_r r^{1-s}/\kappa\lesssim L^{s-1}N^{-s}$, we obtain
\begin{align*}
 NL\|r\Phi/\kappa\|_s
    &\lesssim N^{1-s} L^s m\lesssim G_s ,\\
 \nu NL^2\|rW/\kappa^3\|_s
    &\le \nu NL^2\sup_r(r^{1-s}/\kappa^2)\|W/\kappa\|_0
      \lesssim N^{-s}L^s m\lesssim G_s ,
\end{align*}
where the second inequality uses $\kappa\ge N\ge1$.

\emph{Step 3. The radial equations.} The full tangential equation has the source
$\chi+2\nu nl W/\kappa^4-2in\Phi/\kappa^2$.
Applying Lemma~\ref{rw10:tailtang} to this equation and Lemma~\ref{rw10:tailscalar}
to the $W$ equation with the additional terms $2\nu nl T\Omega$ and
$4in^2l\Phi/\kappa^2$ in the weak norm, we get
\[
 \nu\|D_k W\|_s+\nu L\|r\kappa S\Omega\|_s+L\|r\Phi\|_s
 \lesssim G_s .
\]
The Laplacian of the poloidal part is
$(iW/r,-n(W/\kappa^2)',-l[2W/\kappa^2+r(W/\kappa^2)'])$. For
the tangential part, we use
$\Delta_{n\pm1,l}(r\Omega)=r S\Omega+2(1-\gamma)\Omega'
\mp2n\Omega/r$ and the axial component $-n\Delta_{n,l}\Omega$.
By the last estimate and the elliptic estimate for $\kappa\Omega$,
we obtain the bound for $\nu\|\Delta_lV\|_Y$. For $n=0$, we use
$(K,t)=(\Delta_{1,l},s-1)$ with the source $-lF_3'+il^2F_r$, and
\eqref{engout:Itang} for the separate Dirichlet swirl. The radial and axial components of the poloidal
Laplacian are $iW/r$ and $-W'/(lr)$.

\emph{Step 4. The Hessian and the pressure.} By the weighted Dirichlet elliptic regularity with the weights
$r^{-2s}$ and $r^{2-2s}$ on the fixed disk, both of which are $A_2$ weights, we obtain the Cartesian Hessian, including the
horizontal angular derivative, which commutes with the rotation. The pressure satisfies the natural Neumann equation
with the flux of $F+\nu\Delta_lV$ and the additional source
$-4l\Phi$ with zero flux. We apply the weighted gradient projection to the flux and the
second-order Neumann estimate with the weight $r^{2-2s}$ to the additional source.
For the horizontal part, we use
\[
\|r^{-s}v\|_2\lesssim_s\|r^{1-s}D_{\PlanePoint}v\|_2+\|r^{1-s}v\|_2 ,
\]
which follows by integrating the radial derivative of $r^{2-2s}|v|^2$ with
an inner cutoff. For a Cartesian component $f$, the angular derivative satisfies $|\partial_\theta f|\le r|\nabla_{\PlanePoint} f|$.
Summing the squares over the angular modes, we obtain \eqref{engout:leftgraph-est}.
\end{proof}

\subsection{Axial-region divergence sources and their wall functional}
\label{engout:centerweak}
Under the assumptions of Section~\ref{engout:center}, let
$b_0=(\nu N^2/L)^{1/4}$, $R=R_0$ and $\vartheta=\sqrt{\nu L}$.

\begin{lemma}[Axial estimate for a divergence source]\label{rw10:axweak}
Let $(A-\nu T)w=j_1'+j_2$ and $T\phi=w$ with
$w(1)=\phi(1)=0$, and let $J=\|\rho(j_1,j_2/k)\|_s$. Then
\begin{align}
 \nu\| (\rho w',kw)\|_s+\vartheta\|\rho r w\|_s
 +\vartheta N b_0^{-s}\|D_k\phi\|_0
 +\nu\beta (R+p)^{3/2}|\phi'(1)|\le C J .\label{engout:centerweak-est}
\end{align}
\end{lemma}
\begin{proof}
\emph{Step 1. The bounds for $w$.} We first take $\rho=1$. By the real and imaginary parts of the equation and
$N\|w\|_s^2\le\|rw\|_s\|D_k w\|_s$,
we have $\nu\|D_k w\|_s+\vartheta\|rw\|_s\lesssim\|(j_1,j_2/k)\|_s$.
An additional source $f_b$ supported on $r>3/4$ contributes at most $R^{-1}\|f_b\|_s$ to this bound, since its inner product with $w$ is at most
$C\|f_b\|_s\|rw\|_s$. For the general case, we use the regularized weight $\omega$ from the proof of Lemma~\ref{rw10:axscalar}. For $u=\omega w$, we have
\[
 (A-\nu T)u=(\omega j_1)'+\omega j_2-\omega'j_1-\nu[T,\omega]w .
\]
Since $\omega\lesssim\rho$, $|\omega'|\lesssim\tau R\omega$,
$|\omega''|\lesssim\tau^2R^2\omega$ and the derivatives are supported
on $r>7/8$, the two wall sources satisfy
\begin{align*}
 R^{-1}\|\omega'j_1\|_s&\lesssim\tau J,\\
 R^{-1}\nu\|[T,\omega]w\|_s
 &\lesssim\tau\nu\|D_ku\|_s+\tau^2\nu R\|ru\|_s .
\end{align*}
Here $\nu R=\vartheta$. Taking $\tau$ small enough and using $\omega\asymp_\tau\rho$, we obtain the bounds for $\rho w'$, $\rho kw$ and $\rho rw$.
To remove $\rho$ from the estimate for $kw$, let $\WallDistance=1-r$
and $\ell=1/(8p)$. Integrating $\partial_{\WallDistance}(\WallDistance|w|^2)$
with a cutoff equal to one on $\WallDistance<\ell$ and zero on
$\WallDistance>2\ell$, we obtain
\[
 \|w\|_{s,\WallDistance<\ell}\lesssim
 \|\WallDistance w'\|_{s,\WallDistance<2\ell}
 +\|w\|_{s,\ell<\WallDistance<2\ell}.
\]
Here $k\asymp p$ on $\WallDistance<2\ell$ and
$\rho\ge\min(1,p\WallDistance)$. Multiplying by $p$ gives
$\|kw\|_s\lesssim\|\rho w'\|_s+\|\rho kw\|_s$.

\emph{Step 2. The bound for $\phi$.} We have
$\|D_k\phi\|_0^2\le 2|(w,\phi)_0|$, since the drift term
at $t=0$ is at most half the angular and axial potential
by $2N^2L^2/\kappa^4\le k^2/2$.
If $b_0$ is bounded below, then $\rho\ge c$, and
$N\|D_k\phi\|_0\le2\|rw\|_0$ suffices.
For small $b_0$, we choose a fixed large $C_0'$ and split the integral at $r=C_0'b_0$.
The inner part of $(w,\phi)_0$ is bounded by
\[
C b_0^s\|\rho rw\|_s\|\phi/r\|_0
\le C b_0^{s-2}J\|D_k\phi\|_0/L .
\]
For the outer part, let $c(r)$ be the outer cutoff divided by $\bar\lambda-r^2$.
Then $|c|+r|c'|\le Cr^{-2}$ and
$r^s(|c|+r|c'|)/\rho\le C b_0^{s-2}$, since $\rho=1$ for $r\le1/2$
and $\rho\ge b_0^{1-s}$ elsewhere. Taking the inner product of the equation with $c\phi$
in $r\,dr$ and integrating the diffusion and $j_1'$ by parts,
we get the same bound for the outer part. Since
$L b_0^2=N\vartheta$, the bound for $\vartheta Nb_0^{-s}\|D_k\phi\|_0$ follows.

\emph{Step 3. The wall derivative: the kernel.} Let $Z_0=(N^2+L^2)r I_N'(Lr)/[\kappa^2 I_N'(L)]$.
By Green's formula, $\phi'(1)=\int r Z_0 w\,dr$. For fixed
$0<\sigma_0\ll1$, we have
\[
 Z_0+r|Z_0'|+rkZ_0\lesssim e^{-cp}r^{\sigma_0}\quad(r<1/2),
 \quad Z_0+p^{-1}|Z_0'|\lesssim e^{-cp(1-r)}\quad(r>1/2).
\]
Indeed, $T^* Z_0=0$, and the positive additional potential in $T^*$
is at most $(16/27)k^2$. Since $1/r,p\lesssim k$, the function
$r^{\sigma_0}e^{c p(r-1)}$ is a supersolution for small $c$ and $\sigma_0$. We apply the maximum principle and, for the derivative, the
rescaled differential equation on intervals of length
comparable to $1/k$. On the inner half, the additional
polynomial factor $rk$ is bounded after reducing $c$.

\emph{Step 4. The wall derivative: the estimate.} For $p\ge R$, by the Cauchy--Schwarz inequality and the two bounds for $Z_0$, we have
\[
 |\phi'(1)|\le \|kw\|_s
  \left(\int_0^1\!r^{1+2s}|Z_0|^2 k^{-2}dr\right)^{1/2}
  \lesssim p^{-3/2}\|kw\|_s ,
\]
since $k\gtrsim p$ and the integral of the squared exponential over the outer half is $O(p^{-1})$. For $p<R$, let $b_*=C R^{-1/2}$ with $C^2\gg C_0$ and $h=R^{-1}$. We split the integral smoothly into the parts supported in $r<2b_*$, in $1-r<2h$ and in the remaining interval. By $k^{-1}\le r/N$ in the first part and by $w(1)=0$ and $\rho\ge\beta$ in the second, we have
\begin{align*}
 |I_{\rm ax}|&\lesssim e^{-cp}\|kw\|_s
     \left(\int_0^{2b_*}r^{3+2s+2\sigma_0}dr\right)^{1/2}
     \lesssim (J/\nu)e^{-cp}R^{-(2+s+\sigma_0)/2},\\
 |I_{\rm wall}|&\lesssim \beta^{-1}\|\rho w'\|_s\int_0^{2h}\sqrt{\WallDistance}\,d\WallDistance
     \lesssim (J/\nu)\beta^{-1}R^{-3/2}.
\end{align*}
Both bounds are at most $CJ\beta^{-1}\sqrt R/L$, since $\nu=L/R^2$ and
$\beta^{-1}\sqrt R=R^{1-s/2}p^{-(1-s)/2}$. In the remaining interval, let $z=\chi r Z_0/(\lambda-r^2)$, where $\chi$ is the remaining cutoff, on whose support $r^2-a\gtrsim r^2$. Multiplying the equation by $z$ and integrating in $dr$ (without complex conjugation), we get
\begin{align*}
 il I_{\rm mid}
 &=\int(-j_1z'+j_2z)\,dr
   +\nu\int\big[-w'z'+b_Tw'z-k^2wz\big]dr,\\
 L|I_{\rm mid}|&\lesssim J
      \|r^{s-1/2}\rho^{-1}(z',z/r,kz)\|_{L^2(dr)} .
\end{align*}
Here we used $|b_T|\lesssim1/r$, that $z$ vanishes near both endpoints, and $\nu\|(\rho w',kw)\|_s\lesssim J$. The last factor satisfies
\[
 \|r^{s-1/2}\rho^{-1}(z',z/r,kz)\|_{L^2(dr)}
 \lesssim e^{-cp} b_*^{s+\sigma_0-2}
       +\beta^{-1}(\sqrt p+\sqrt R)
 \lesssim \beta^{-1}\sqrt R .
\]
Here the power of $b_*$ comes from the square root of the integral of $r^{2s+2\sigma_0-5}$ from $b_*$ to $1/2$, and
the outer term follows from the exponential bound for $Z_0$ and the derivative of the
wall cutoff. This completes the proof of \eqref{engout:centerweak-est}.
\end{proof}

\subsection{The forced fourth-order equation at the wall}
\label{engout:fourth}

In this subsection, let $n\ge1$, and use the parameters $\delta,q,h$ of Section~\ref{engout:wall}. For $U_{\rm sc}=\mathcal H_n\phi=r\Delta_{n-1,l}(\phi/r)$ and $W=T\phi$, let
\begin{align*}
 P_0\phi&=-\nu TU_{\rm sc}+AW, & P\phi&=P_0\phi+ilc_n\phi,\\
 E(\phi)&=\nu\|D_k W\|_s+\sqrt{\nu Lp}\|D_k\phi\|_0
                   +L\sqrt{\delta p}\|\phi\|_s .
\end{align*}

\begin{lemma}[Fourth-order auxiliary estimate at the wall]\label{rw10:wallfourth}
Let $W(1)=\phi(1)=0$, where $\phi$ is regular at the axis, and let $P\phi=j_1'+j_2+f$. Then
\begin{equation}\label{engout:wall4}
 E(\phi)+\nu h^{-3/2}|\phi'(1)|
 \lesssim_s\|(j_1,j_2/k)\|_s+\sqrt{\delta/p}\|f\|_s .
\end{equation}
\end{lemma}
\begin{proof}
\emph{Step 1. The operator $P_0$ with a weak source.} In \eqref{engin:visc-explicit} take the interval length to be $1$ and the axial frequency to be $L$. With $m=1$, this gives
\begin{equation}\label{engout:visc-input}
 m\asymp_s1,\quad |m'|\lesssim_s k,\qquad
 -\Re(TU_{\rm sc},mW)_s\gtrsim_s\|D_k(U_{\rm sc},W)\|_s^2 .
\end{equation}
For a weak source of size $J$ in the equation for $P_0$, taking the real and
imaginary parts of the inner product with $mW$, as for \eqref{engout:wall-dir}, we get
$\nu(\|D_k(U_{\rm sc},W)\|_s+h^{-1}\|W\|_s)\lesssim J$ and
$|(AW,z)_s|\lesssim J\|D_kz\|_s$ for all $z$ with zero wall value.
If $p\delta\ge1$, the bound for $\phi$ follows from the elliptic estimate
$\|D_k\phi\|_s+p\|\phi\|_s\lesssim\|W\|_s/p$.
If $p\delta<1$, let $T^{*,s}b=z$ with $b(1)=0$ and $\|z\|_s=1$.
Then $\|D_k b\|_s\lesssim p^{-1}$, $\|b\|_s\lesssim p^{-2}$,
and, by the differential equation, $\|b''\|_{2,r>1/2}\lesssim1$.
On the outer annulus, we have $|b'|\lesssim p^{-1/2}$ and $|b|\lesssim \WallDistance/\sqrt p$.
On $\WallDistance<C\delta$, the corresponding part of $(W,b)_s$ is bounded by
$C\delta^{3/2}p^{-1/2}\|W\|_s\lesssim J/(L\sqrt{\delta p})$.
Elsewhere, we take the inner product of the equation with $b\eta(\WallDistance/\delta)/\bar A$, as in the proof of
\eqref{engout:wall-slope}. The $D_k$ norm of this function is at most
$C/(L\sqrt{\delta p})$. Indeed, writing $x=1-r$, split the support into $C\delta<x<1/p$ and $x\ge\max(C\delta,1/p)$. On the first part within $r>1/2$,
\[
 |D_k(b\eta/\bar A)|\lesssim (L\sqrt p\,x)^{-1}.
\]
On the second part, $|A|^{-1}\lesssim p/L$ and
$|(1/\bar A)'|\lesssim p^2/L$, so that the norm is bounded by
$C(p\|D_kb\|_s+p^2\|b\|_s)/L\lesssim 1/L$.
The same bound holds on $r\le1/2$, where $|A|\gtrsim L$.
This gives $L\sqrt{\delta p}\|\phi\|_s\lesssim J$.
The bound for the gradient term follows from $\|D_k\phi\|_s^2\lesssim\|W\|_s\|\phi\|_s$.

\emph{Step 2. The operator $P_0$ with the source $f$.} We first solve $(A-\nu T)W_0=f$ and $T\phi_0=W_0$ with
Dirichlet conditions. We claim that, in addition to \eqref{engout:wall-dir},
$L\|\WallDistance W_0\|_s\lesssim\|f\|_s$. Choose $\chi=1$ on $r\le1/2$
and $\chi=0$ on $r\ge4/5$. For $\zeta=\chi,1-\chi$ put
$u_\zeta=\zeta W_0$. By the Dirichlet estimate above,
\begin{align*}
 (A-\nu T)u_\zeta
 &=\zeta f-\nu\{2\zeta'W_0'+(\zeta''+(1-2\gamma)\zeta'/r)W_0\}
 =:f_\zeta,\\
 \|f_\zeta\|_s&\lesssim\|f\|_s+\nu\|D_kW_0\|_s\lesssim\|f\|_s .
\end{align*}
On $\operatorname{supp}\chi$, $a-r^2\gtrsim 1+(a-1)_+$.
The real and signed imaginary parts yield
\begin{align*}
 L(1+(a-1)_+)\|u_\chi\|_s^2
 &\lesssim\|f_\chi\|_s\|u_\chi\|_s+\nu\|D_ku_\chi\|_s^2\\
 &\lesssim\|f\|_s\|u_\chi\|_s+|l\Im\lambda|\|u_\chi\|_s^2 .
\end{align*}
Absorb the last term. For $u=u_{1-\chi}$ write
$dm=(N^2+L^2)r\kappa^{-2}dr$, $b=l(a-r^2)$. By symmetry of $T$
in this measure and $|b'|\le2L$,
\begin{align*}
 \|bu\|_m^2
 &=\Im(f_{1-\chi},bu)_m-\nu\Im\int b'u'\bar u\,dm\\
 &\lesssim \|f\|_s\|bu\|_m+\nu L\|u'\|_m\|u\|_m
 \lesssim \|f\|_s\|bu\|_m+(Lh^3/\nu)\|f\|_s^2 .
\end{align*}
Here $dm\asymp r^{1-2s}dr$ on the outer annulus.
Since $Lh^3\le\nu$, this also bounds $\|bu\|_s$ by $C\|f\|_s$.
The claim follows from $\WallDistance\le|a-r^2|+\delta$ and $L\delta h^2\le\nu$.
Taking the inner product of $T\phi_0=W_0$ with $\phi_0$ and using Hardy's inequality at the wall, we get
$L\|D_k\phi_0\|_s\lesssim\|f\|_s$. Using this for $p\delta\le1$
and the elliptic estimate for $p\delta\ge1$, we obtain
$E(\phi_0)\lesssim\sqrt{\delta/p}\|f\|_s$. The error in the
$P_0$ equation is the weak source
$\nu T(\mathcal H_n-T)\phi_0$, whose norm, by
\eqref{engout:spin-difference} and \eqref{engout:wall-dir}, is bounded by
$C\nu\|D_kW_0\|_s\lesssim \min(\delta,p^{-1})\|f\|_s$.

\emph{Step 3. The curvature term.} In the estimate for $P_0$, we treat $-il c_n\phi$ as a source of the second type. Since $0<c_n\le4$, its contribution is
\[
 \sqrt{\delta/p}\, L\|c_n\phi\|_s
   \le 4p^{-1} L\sqrt{\delta p}\|\phi\|_s\le 4p^{-1}E(\phi).
\]
Let $C$ be the constant in the estimate for $P_0$. If $p\ge8C$,
this contribution is at most $E(\phi)/2$, and \eqref{engout:wall4} for $E(\phi)$ follows.
For bounded $p$, suppose that the estimate fails. Then there is a
sequence with $E(\phi_j)=1$ and $\nu_j\to0$ for which the data norm in
\eqref{engout:wall4} tends to zero. Passing to a subsequence, we assume that $n$ is fixed
and $l_j\to l_*$ with $|l_*|\ge\ell_0$. By the estimate for $P_0$, we have
\[
 1\le o(1)+C\sqrt{\delta_j}\|\phi_j\|_s .
\]
Apply Step~2 with $\widetilde f_j=f_j-il_jc_n\phi_j$ and put
$v_j=\sqrt{\delta_j}\phi_{0,j}$. Let $J_j$ denote the weak data norm.
Since $p_j$ is bounded and $L_j=|l_j|\ge\ell_0$,
\[
 \sqrt{\delta_j}\|\widetilde f_j\|_s\lesssim 1,\qquad
 E(\phi_j-\phi_{0,j})
 \lesssim J_j+\delta_j\|\widetilde f_j\|_s=o(1).
\]
Here we applied Step~1 to the weak source and the error of Step~2.
The bound $L_j\|D_k\phi_{0,j}\|_s\lesssim\|\widetilde f_j\|_s$ gives
\[
 \|D_k v_j\|_s\lesssim1,\qquad
 \|\sqrt{\delta_j}\phi_j-v_j\|_s
 \le (L_j\sqrt{p_j})^{-1}E(\phi_j-\phi_{0,j})=o(1).
\]
For $0<\eta<1$, we also have
\[
 \|v_j\|_{s,(0,\eta)}
 \le\eta\|v_j/r\|_s\le(\eta/n)\|D_kv_j\|_s .
\]
By Rellich's theorem on $[\eta,1]$ and then letting $\eta\to0$,
we get $\sqrt{\delta_j}\phi_j\to v$ strongly in $L_s^2$ along a
subsequence. By the last three estimates, $v\ne0$, $D_{k_*}v\in L_s^2$ and
$v(1)=0$. The coefficients converge with their derivatives on compact
subintervals of $(0,1)$. Denoting their limits by $T$ and $c_n$, we claim that, in the sense of distributions,
\[
 (a_0-r^2)Tv+c_nv=0\quad(a_j\to a_0<\infty),\qquad
 Tv=0\quad(a_j\to\infty),
\]
where the second equation is obtained after division by $a_j$.
Indeed, for a test function supported in a compact subinterval of $(0,1)$, we move the four derivatives in the viscous term to the test function, and the term is bounded by $C\nu_j\|\sqrt{\delta_j}\phi_j\|_s\to0$. In the first case, we have $a_0\ge1$, so that we can divide by $a_0-r^2$ on every such subinterval. With $dm_*=r\kappa_*^{-2}dr$ for the limiting coefficient, by \eqref{engout:picone}, we get, respectively,
\begin{align*}
 0&=\int\!\left(|D_{k_*}v|^2-\frac{c_n}{a_0-r^2}|v|^2\right)dm_*
       \ge\tfrac12\int|D_{k_*}v|^2dm_* ,\\
 0&=\int |D_{k_*}v|^2\,dm_* .
\end{align*}
If $a_0=1$, we approximate $v$ by compactly supported functions in the Dirichlet form norm. By~\eqref{engout:picone}, the potential form is bounded in this norm, so that the identity passes to the limit. In both cases, we get $v=0$, which is a contradiction.

\emph{Step 4. The wall slope.} We apply \eqref{engout:wall-slope} to
$(A-\nu T)W=j_1'+j_2+f-ilc_n\phi+\nu T(U_{\rm sc}-W)$, where
the additional terms are bounded by $E(\phi)$.
This completes the proof of \eqref{engout:wall4}.
\end{proof}

The two horizontal circular components have angular orders $n+1$ and $n-1$. We solve for the upper component $v=V_\theta-iV_r$ and recover the remaining derivatives by Lemma~\ref{rw10:axisorder}. Let $m=n+1$ and
\[
 K_v=\nu\|kD_kv\|_s,\qquad J_v=\nu\|\kappa\Delta_{m,l}v\|_s .
\]

\begin{lemma}[Dirichlet estimates for the upper circular component]\label{rw10:wallspin}
For the Dirichlet equation $(A-\nu\Delta_{m,l})v=f$, we have
\begin{align}
 J_v+K_v&\lesssim\|\kappa f\|_s,\qquad
 K_v\lesssim\delta\|kf\|_s,\label{engout:wallspinrough}\\
 J_v&\lesssim \sqrt{\delta p}\|D_k f\|_s .\label{engout:wallspinsmooth}
\end{align}
The estimate with one derivative of $f$ allows an arbitrary wall trace.
\end{lemma}
\begin{proof}
\emph{Step 1. Proof of \eqref{engout:wallspinrough}.} For $t=s-1,s,s+1$ the real part of the form of $-\Delta_{m,l}$
is $\|v'-tv/r\|_t^2+(m^2-t^2)\|v/r\|_t^2+L^2\|v\|_t^2$.
Since $m\ge2>s+1$, it dominates $c_s\|D_kv\|_t^2$.
The collar argument for the mass near the outer critical circle also holds
for $t=s+1$, as the weight there is comparable to one.
Thus the proof of \eqref{engout:wall-dir} gives
$\nu\|D_kv\|_t\lesssim h\|f\|_t$ at all three exponents.
Combining $t=s,s+1$ with $k^2=L^2+n^2/r^2$ and $h\le\delta$
proves the second estimate.
The argument for $L\|\WallDistance W_0\|_s$ in the proof of Lemma~\ref{rw10:wallfourth} applies to $\Delta_{m,l}$ with the exponents $s$ and $s-1$, where we use a cutoff at the axis,
the real and imaginary parts, and the multiplier
$(a-r^2)v$ on the outer annulus. This gives
$\nu\|\kappa\Delta_{m,l}v\|_s\lesssim\|\kappa f\|_s$.
We also have $\|kD_kv\|_s\lesssim_s\|\Delta_{m,l}v\|_s$. Indeed,
we take the inner products of $-\Delta_{m,l}v$ with $L^2v$ and $v/r^2$ in the $s$ weight, where
the real part of the second one, after conjugation by $r^{-s-1}$,
has the coefficient $m^2-(1+s)^2>0$. This proves the first estimate.

\emph{Step 2. Proof of \eqref{engout:wallspinsmooth}.} For $p\delta\ge1$, the estimate follows from the first inequality in \eqref{engout:wallspinrough}
and $\|\kappa f\|_s\lesssim\|D_k f\|_s$.
Let $p\delta<1$. We extend $f(r)e^{im\theta}$ radially by a smooth reflection
on the outer annulus and convolve with a rotationally invariant mollifier of scale $\delta$ on the disk. With $D_f=\|D_k f\|_s$, the resulting function
$f^\sharp$ satisfies
\[
 \|f-f^\sharp\|_s+\delta^2\|\Delta_{m,l}f^\sharp\|_s
 \lesssim\delta D_f,\qquad
 \|D_k f^\sharp\|_s\lesssim D_f,\qquad
 \|f^\sharp\|_{\infty,r>1/2}\lesssim p^{-1/2}D_f .
\]
Indeed, by the Cauchy--Schwarz inequality
and the $A_2$ condition on balls, integrating over overlapping balls of
comparable radius, we see that the averages over balls of radius
at most $C\delta$ are bounded on $L^2(r^{-2s}d\PlanePoint)$. The first-order error follows by the fundamental theorem of calculus, integrating these
bounds over smaller radii, and the differentiated mollifier has $L^1$ norm at most $C/\delta$, where $L\delta<1$. The reflection is only used away from the axis.
The last inequality is the one-dimensional trace bound on a fixed collar.
We compare $v$ with $v_c=\eta(\WallDistance/\delta) f^\sharp/A$, where $\eta=0$ on
$\WallDistance<3\delta$ and $\eta=1$ on $\WallDistance>6\delta$. The omitted wall term and the smoothing error satisfy
\[
 \|\kappa(1-\eta) f^\sharp\|_s\lesssim\sqrt{p\delta}D_f,
 \qquad \|\kappa(f-f^\sharp)\|_s\lesssim p\delta D_f .
\]
In the diffusion of $v_c$ on the outer annulus, the second derivative of the
reciprocal contributes at most
$C\nu p L^{-1}p^{-1/2}\|(\WallDistance+\delta)^{-3}\|_2 D_f
\lesssim\sqrt{p\delta}D_f$, and
the term with the first derivative of $f^\sharp$ is bounded by
$C\nu p L^{-1}\delta^{-2}D_f=Cp\delta D_f$.
The term with $\Delta_{m,l} f^\sharp$ satisfies the same bound by the smoothing inequality.
On the inner half, $|A|\gtrsim L$, and the reciprocal is smooth and bounded.
Applying \eqref{engout:wallspinrough} to $v-v_c$, we obtain \eqref{engout:wallspinsmooth}.
\end{proof}

\begin{lemma}[Closing the auxiliary wall problem]\label{det:wallphysaux}
Let the wall and exterior parameters be as in Section~\ref{engout:wall}. For $n\ge1$, let $\Phi_D(1)=W_D(1)=\Omega_D(1)=0$ in the coupled auxiliary system with a physical force $F$. Its solution satisfies
\[
 E(\Phi_D)+\nu h^{-3/2}|\Phi_D'(1)|+J_{v_D}+K_{v_D}\lesssim\|F\|_{\ForcingSpace} .
\]
\end{lemma}
\begin{proof}
\emph{Step 1. The pressure.} We remove the natural pressure
$P_F$ of the force, with weak Neumann flux $F_r$. The upper circular force is
$H_F=F_\theta-iF_r+i(\partial_r-n/r)P_F$ in the common phase convention. With $V_r=i\Phi/r$, the circular component of the remaining pressure
$\pi$ is $i(\partial_r-n/r)\pi$.
By the weighted projection estimate, we have
$\|\kappa H_F\|_s+\|(F_1,F_2/k)\|_s\lesssim\|F\|_Y$.
For the auxiliary problem with $W(1)=\Phi(1)=\Omega(1)=0$, the remaining
pressure satisfies $\Delta_{n,l}\pi=-4l\Phi$ and $\pi'(1)=0$.
Its upper circular component $z=i(\partial_r-n/r)\pi$ has angular order $n+1$, and by the weighted Neumann
estimate for the second derivatives, it satisfies
$\|D_k z\|_s\lesssim L\|\Phi\|_s$.

\emph{Step 2. The coupling.} Let $E_{\mathrm b}=E(\Phi)+\nu h^{-3/2}|\Phi'(1)|$.
Since $W-2nl\Omega=\mathcal H_n\Phi-2nv/r$, the second coupled equation gives
\[
 P\Phi=-g-2\nu nT(v/r),\qquad -g=(-F_1)'-F_2 .
\]
For a test function $z_0$ with $z_0(1)=0$, integration by parts gives
\[
 \nu n|(T(v/r),z_0)_s|
 \lesssim\nu\|(n/r)(v',kv)\|_s\|D_kz_0\|_s
 \le K_v\|D_kz_0\|_s.
\]
By Lemma~\ref{rw10:wallfourth}, we get $E_{\mathrm b}\le C(\|F\|_{\ForcingSpace}+K_v)$.
In the circular equation, we decompose $v$ into the solutions with the sources $H_F$ and $z$ and the solution with
the auxiliary boundary value $B=-n\Phi'(1)/\kappa(1)^2$.
By \eqref{engout:wallspinrough}, the two volume sources contribute to $K_v$ at most
$C\|F\|_Y+C\delta L\|\Phi\|_s$, and
by \eqref{engout:wallspinsmooth}, the pressure contributes to $J_v$ at most $CL\sqrt{\delta p}\|\Phi\|_s$.

\emph{Step 3. The boundary value.} Let $v_c=B\chi(\WallDistance/h)$ and $f_c=(A-\nu\Delta_{n+1,l})v_c$. Since $k\asymp p$, $ph\le1$ and $|A|\lesssim \nu h^{-2}$ on the collar, we have
\[
 |f_c|\lesssim\nu h^{-2}|B|\,\mathbf1_{\WallDistance<Ch},\quad
 \|\kappa f_c\|_s\lesssim \nu p h^{-3/2}|B| .
\]
For $t=s,s+1$ and each $z$ with zero wall value, integrating $z'$ from the wall, we get
\[
 |(f_c,z)_t|\lesssim\nu h^{-2}|B|\int_0^{Ch}\!\sqrt{\WallDistance}\,d\WallDistance\,\|D_kz\|_t
          \lesssim\nu h^{-1/2}|B|\,\|D_kz\|_t .
\]
We apply the weak gradient bound with both exponents to $v_B-v_c$, where $k\le L+n/r$, and the first estimate in \eqref{engout:wallspinrough} to the same function. Together with the corresponding bounds for the derivatives of $v_c$, this gives
\begin{align*}
 K_{v,B}&\lesssim\nu p h^{-1/2}|B|
       \lesssim h\,(n/p)\,\nu h^{-3/2}|\Phi'(1)|\le ChE_{\mathrm b},\\
 J_{v,B}&\lesssim\nu p h^{-3/2}|B|
       \lesssim (n/p)\,\nu h^{-3/2}|\Phi'(1)|\le CE_{\mathrm b} .
\end{align*}

\emph{Step 4. Conclusion.} By the definition of $E(\Phi)$, we have
\[
 \delta L\|\Phi\|_s=\sqrt{\delta/p}\,L\sqrt{\delta p}\|\Phi\|_s
   \le\sqrt{\delta/p}\, E_{\mathrm b} .
\]
Therefore,
\[
 K_v\le C\|F\|_{\ForcingSpace}+C(\sqrt{\delta/p}+h)E_{\mathrm b},\quad
 E_{\mathrm b}\le C\|F\|_{\ForcingSpace}+C(\sqrt{\delta/p}+h)E_{\mathrm b},\quad
 J_v\lesssim\|F\|_{\ForcingSpace}+E_{\mathrm b} .
\]
Since $h\le\delta$ and $L\ge\ell_0$, for $\nu$ sufficiently small,
$C(\sqrt{\delta/p}+h)\le1/2$, and the estimate follows.
For existence use the mixed realization of $T\mathcal H_n$ in
Appendix~\ref{seriesI:fredholm} with $\Phi(1)=T\Phi(1)=0$.
At fixed mode this gives index zero for $P$, and
\eqref{engout:wall4} gives injectivity. First solve for smooth regular
sources and then extend the inverse by \eqref{engout:wall4} to the weak data.
Given $\Phi_j$, solve the pressure and circular equations for $v_j$
and set $P\Phi_{j+1}=-g-2\nu nT(v_j/r)$. Applying Steps~2 and~3 to differences gives
\[
 E_{\mathrm b}(\Phi_{j+1}-\Phi_j)
 \le C(\sqrt{\delta/p}+h)E_{\mathrm b}(\Phi_j-\Phi_{j-1}).
\]
The limit solves the reduced system. The recovery argument of
Section~\ref{engrec:section} applies also with the auxiliary traces,
since $\Phi(1)=0$ and $\pi'(1)-i\nu(W-2nl\Omega)(1)=0$.
\end{proof}

\begin{proposition}[Nonaxisymmetric no-slip estimate at the wall]\label{rw10:wallphys}
For $n\ge1$ in the wall and exterior ranges, the solution of \eqref{engout:vel} with the body force $F$ satisfies
\begin{equation}\label{engout:wallphys}
 E(\Phi)+J_v+K_v+\nu h^{-1/2}|W(1)|\lesssim\|F\|_Y .
\end{equation}
In particular, $\nu\|\nabla_l^2V\|_Y$ in this mode is bounded by $C\|F\|_Y$.
\end{proposition}
\begin{proof}
\emph{Step 1. The lift.} We use the divergence-free lift with
$\Psi=\WallDistance^2\eta(\WallDistance/h)/2$ and $\Omega_*=0$, where $\WallDistance=1-r$, $\eta=1$ near zero and $\eta$ vanishes outside a fixed collar in the rescaled variable. Without pressure, its physical residual satisfies
$\|F_*\|_Y\lesssim\nu h^{-1/2}$. Indeed, the derivatives of order $j$ of the velocity are bounded by
$Ch^{1-j}/p$, the radial component is
$O(h^2)$, and $|A|\lesssim\nu h^{-2}$ on its support, where we use
$p\ge L$, $ph\le1$ and $Lh^3\le\nu$.
The sum of its norms $E$, $J_v$ and $K_v$ is bounded by $C\nu h^{-1/2}$, where the two terms with $\Phi$
use $\sqrt p h^2\le\delta^{3/2}$ and
$\sqrt p h^3\le\delta^{5/2}$.

\emph{Step 2. The homogeneous solution.} We subtract from the lift the auxiliary solution with the force $F_*$ and denote the difference by the subscript $b$. The coupled variable and the scalar fourth-order variable satisfy
\[
 U_b=W_b-2nl\Omega_b
    =\mathcal H_n\Phi_b-2nv_b/r=-ir(\Delta_l V_b)_r .
\]
Thus $U_b(1)=W_b(1)=1$ even when $\Phi_b'(1)\ne0$. Since the
lift has zero pressure and $(F_*)_r(1)=-i\nu$, the pressure of the
homogeneous solution satisfies
\[
 \Delta_{n,l}P_b=-4l\Phi_b,\qquad P_b'(1)=i\nu .
\]
Only the correction for the nonzero Neumann datum is harmonic. Let $\mathcal G=E+J_v+K_v$. By Lemma~\ref{det:wallphysaux} and the normalized coupled moment of Section~\ref{engwk:sec}, we have
\[
 U_b(1)=W_b(1)=1,\quad \Phi_b(1)=\Omega_b(1)=0,\quad
 |\Phi_b'(1)|\gtrsim h,\qquad \mathcal G_b\lesssim\nu h^{-1/2}.
\]

\emph{Step 3. The correction.} We apply Lemma~\ref{det:wallphysaux} to $F$, and let $c=-\Phi_D'(1)/\Phi_b'(1)$. Adding $c$ times the homogeneous solution, we get
\begin{align*}
 \Phi'(1)&=\Phi_D'(1)+c\Phi_b'(1)=0,\qquad W(1)=c,\\
 \mathcal G+\nu h^{-1/2}|W(1)|
 &\le \mathcal G_D+|c|(\mathcal G_b+\nu h^{-1/2})\\
 &\lesssim \mathcal G_D+\nu h^{-3/2}|\Phi_D'(1)|.
\end{align*}
This proves \eqref{engout:wallphys}.
By the reconstruction \eqref{engout:laprec} and the weighted Dirichlet
estimate for the Hessian, we obtain the physical second derivatives, including the
horizontal circular component of order zero for $n=1$.
\end{proof}

\begin{corollary}[Wall estimate with differentiable physical data]\label{rw10:wallsmoothphys}
Under the assumptions of Proposition~\ref{rw10:wallphys}, its right-hand side can also be replaced by
\[
 \sqrt{\delta p}\,\|r^{-s}\nabla_l F\|_{2,n}.
\]
\end{corollary}
\begin{proof}
By the bound for the Cartesian
first derivatives, the natural Neumann projection satisfies
$\|D_kH_F\|_s\lesssim\|r^{-s}\nabla_l F\|_{2,n}$, since the projected circular component has the order
$n+1$. The same bound holds for $\|g/\kappa\|_s$. Indeed, we have
\[
 g=n\operatorname{curl}_{\PlanePoint} F_h+lr F_3'
    +2l n^2F_3/\kappa^2-2nL^2rF_\theta/\kappa^2-il^2rF_r ,
\]
and after division by $\kappa$, the coefficients of the undifferentiated horizontal and axial components
are bounded by $CL$, so that the
horizontal mode of order zero remains regular. In \eqref{engout:wall4}, we take $g$
as a source $f$, which contributes $\sqrt{\delta/p}\|g\|_s$. In the
circular estimates, we use \eqref{engout:wallspinsmooth} for
$J_v$ and $K_v\lesssim\delta\|kH_F\|_s$ for $K_v$.
The contraction and the wall correction of Proposition~\ref{rw10:wallphys} apply with this bound for the force.
\end{proof}

\subsection{Closing the coupled estimates in the axial region}
\label{engout:center-full}

Under the assumptions of Section~\ref{engout:center}, let $N\ge1$, and let $R=R_0$, $\vartheta=\sqrt{\nu L}$ and $b_0=(\nu N^2/L)^{1/4}$, as in Lemma~\ref{rw10:axweak}.

\begin{lemma}[Axial tangential estimate with one derivative on the force]\label{rw10:axstrongsw}
The regular solution of $(A-\nu S)y=f$ with $y(1)=0$ satisfies
\begin{equation}\label{engout:centerstrongsw}
 \vartheta\big(\|\rho r\kappa Sy\|_s+\|\kappa^2D_ky\|_s\big)
 \lesssim b_0^{-s}\|\kappa D_k f\|_0 .
\end{equation}
The wall trace of $f$ can be arbitrary.
\end{lemma}
\begin{proof}
\emph{Step 1. Zero wall trace.} Let $v=\kappa y$ and $g_*=\kappa f$, and let $H$ be the self-adjoint
operator of Lemma~\ref{rw10:tailtang}, so that $(A+\nu H)v=g_*$.
Let $J=\|H^{1/2}v\|_0$, $B=\|rv\|_0$ and $G=\|H^{1/2}g_*\|_0$, where the form norm is equivalent to $\|D_k v\|_0$.
We first assume that $g_*(1)=0$ and that $\lambda$ is real. By the real and imaginary parts of the inner product with $v$
and $|(g_*,v)_0|\le G B/N$, we have
$N\vartheta J+NL B\lesssim G$. Taking the inner product with $Hv$, where the derivative of $r^2$ gives a term bounded by $2L B J$, we get
\[
\nu\|Hv\|_0^2\le GJ+2LBJ\lesssim \frac{G^2}{N\vartheta},\qquad
\vartheta\|Hv\|_0\lesssim b_0^{-1}G .
\]

For the second endpoint, let $b=a-r^2$,
$K=\nu\|H^{3/2}v\|_0$, $M=L\|H^{1/2}(bv)\|_0$ and
$Z=\vartheta\|r H v\|_0$. By the equation, $Hv(1)=0$. Expanding
$\|H^{1/2}g_*\|_0^2$ and using $[H,b]v=4(rv'+v)$ and
$\Im(Hv,v)_0=0$, we get $K^2+M^2\le G^2+CZG$.
By $H(bv)=bHv+[H,b]v$, we also have
\[
 Z^2\le KM+\nu L a_+\|Hv\|_0^2
       +\nu L|\Re(Hv,[H,b]v)_0|
 \lesssim KM+G^2+ZG .
\]
Therefore, $Z\lesssim G$. Interpolating between $\|rHv\|_0$ and $\|Hv\|_0$,
we obtain $\vartheta\|rHv\|_s\lesssim b_0^{-s}G$.
For complex $\lambda$, the additional source has form norm at most
$|l\Im\lambda|J$, which is bounded by means of the estimate for $J$ after taking $\epsilon$ small.

\emph{Step 2. Nonzero wall trace.} Let $\WallDistance=1-r$ and
$\Gamma^2=N^2+L^2+V_0(1)+il(\lambda-1)/\nu$, where
$V_0=H+\Delta_{N,l}$ and $\Re\Gamma\asymp|\Gamma|\asymp R+p$.
With a fixed compactly supported cutoff $\eta$, equal to one near zero, let
\[
 v_c=\frac{g_*(1)\eta(p\WallDistance)(1-e^{-\Gamma \WallDistance})}
             {\nu(\Gamma^2+\Gamma)} .
\]
Then $[(\nu H+A)v_c](1)=g_*(1)$. On the support of $v_c$, the coefficient
$c=\nu(k^2+V_0)+A$ of order zero satisfies
$|c-c(1)|\lesssim\nu|\Gamma|^2\WallDistance$ and $|c'|\lesssim\nu|\Gamma|^2$.
In this step, let $G=\|D_k g_*\|_0$. The $D_k$ norm of the residual source of $v_c$ is bounded by
$C\sqrt p|g_*(1)|\lesssim G$. Indeed, after the cancellation of the leading terms, the terms with the exponential are
$(c-c(1))e^{-\Gamma \WallDistance}$ and $O(\nu\Gamma)e^{-\Gamma \WallDistance}$, where $\WallDistance|\Gamma|e^{-c|\Gamma|\WallDistance}$ is
bounded, and the terms with derivatives of the cutoff are bounded by $C\sqrt p|g_*(1)|$ after
integration over a layer of width $p^{-1}$. By the formula for $v_c$, we have
\[
 \vartheta\|\rho rHv_c\|_s\lesssim R|g_*(1)|
 \big(p^{3/2}/|\Gamma|^2+\beta/\sqrt{|\Gamma|}\big)
 \lesssim b_0^{-s}G .
\]
Indeed, $|g_*(1)|\lesssim p^{-1/2}G$, $b_0^2=N/R$, and
\[
 \frac{Rp}{(R+p)^2}+\frac{R\beta}{\sqrt{p(R+p)}}
 \lesssim
 \begin{cases}
 (R/p)^{s/2},&p\le R,\\
 R/p,&p\ge R
 \end{cases}
 \ \le (R/N)^{s/2}.
\]
Applying Step~1 to $v-v_c$ and using Step~4 of the proof of Lemma~\ref{rw10:axscalar} for $\kappa^2D_ky$, we obtain \eqref{engout:centerstrongsw}.
\end{proof}

\begin{proposition}[Coupled auxiliary estimate in the axial region]\label{rw10:axcoupled}
Let $(U,W,\Phi)$ solve the auxiliary equations of Lemma~\ref{rw10:axenergy} with $U(1)=W(1)=\Phi(1)=0$, and let $F_2=g-F_1'$ and
\begin{align}
 D_0&=\|\rho(F_1,F_2/k,Lr\kappa\chi)\|_s,\nonumber\\
 D_2&=t_0^{1/2-s/4}N^{-s/2}
   \big(L\|\kappa D_k\chi\|_0+\|\xi g/r\|_0\big),\quad
 \mathcal D(F)=\min(D_0,D_2).\label{engout:center-inputs}
\end{align}
The auxiliary solution $(\Phi_D,\Omega_D)$, regular at the axis, exists, is unique and satisfies
\begin{equation}\label{engout:auxinput}
 \nu E_a(\Phi_D,\Omega_D)+\nu\beta H^{-3/2}|\Phi_D'(1)|\le C\mathcal D(F),
 \qquad \mathcal D(F)\le C\|\rho F\|_Y .
\end{equation}
\end{proposition}
\begin{proof}
\emph{Step 1. The weight $\xi$.} Let
$d_*=|\lambda|^{1/2}+t_0^{1/4}$, and let $\eta$ be a cutoff supported in
$(N+1)(Lr+d_*/r)<2c$ and equal to one when this quantity is below $c$, where $c$ is small depending on $\ell_0$. On its support, we have $r<1/4$,
$r\gtrsim(N+1)d_*$, $\rho=1$ and $|r^2-\lambda|\asymp r^2$
with $\Re(r^2-\lambda)^{-1}>0$. The equation for $\Phi$ is
\[
 \left[-T+\frac{4n^2}{\kappa^2(r^2-\lambda)}\right]\Phi
  =\frac{-g+\nu TU}{il(r^2-\lambda)} .
\]
For the scalar equation of Lemma~\ref{rw10:axweak}, we take $U=W$ and omit the curvature term. Let $v=\eta\Phi$. We have
\[
 [T,\eta]\Phi=2\eta'\Phi'+(\eta''+b_T\eta')\Phi,
 \qquad b_T=(1-2\gamma)/r .
\]
On the support of these terms, $\xi\lesssim1$ and $r|\eta'|+r^2|\eta''|\lesssim1$, so that their inner product with $\xi^2 v$ is at most $C\|D_k\Phi\|_0\|\xi D_kv\|_0$. For the left-hand side, we use the identity in Step~2 of the proof of Lemma~\ref{rw09:exterior} with the weight $\xi$. This identity only requires $|r(\log\xi)'|\le\sigma$, which holds since
\[
 |r(\log\xi)'|\le\sigma\frac{\xi-1}{\xi}
        \frac{|Lr-d_*/r|}{Lr+d_*/r}\le\sigma.
\]
The three error coefficients are bounded by $8/27$, $\sigma^2$ and $\sigma/2$, and their sum is at most $8/27+1/2<1$ for $0<\sigma<1-s\le1/2$. Since the curvature term has a nonnegative real part on the support of $v$, the same lower bound holds for both equations.

For the source terms, let $f=\eta\xi^2v/(r^2-\bar\lambda)$. On the support of $\eta$, we have $|r^2-\lambda|^{-1}\lesssim r^{-2}$ and $|\partial_r(r^2-\lambda)^{-1}|\lesssim r^{-3}$. Therefore, for $t=0,s$,
\[
 \|r^t(f',f/r,kf)\|_0\lesssim S_t\|\xi D_kv\|_0,
 \quad S_t=\sup_{\mathrm{supp}\eta}\xi r^{t-2}
 \lesssim [(N+1)d_*]^{t-2}.
\]
Here the last inequality uses $r\gtrsim (N+1)d_*$, $\xi\le1+(r/[(N+1)d_*])^\sigma$ and $t+\sigma<2$. Integrating by parts in $r\,dr$, where $f$ vanishes near both endpoints, we have
\begin{align*}
 (j_1'+j_2,f)_0&=-(j_1,f'+f/r)_0+(j_2/k,kf)_0,\\
 (TU,f)_0&=-(U',f'+2\gamma f/r)_0-(kU,kf)_0 .
\end{align*}
For the source $g$, we have
$|(g,f)_0|\lesssim N^{-1}\|\xi g/r\|_0\|\xi D_kv\|_0$.
For the viscous term, $N\nu S_0\lesssim N\nu/[(N+1)d_*]^2\lesssim\vartheta$. Dividing by $\|\xi D_k v\|_0$ and using that $\xi$ is bounded where $\eta\ne1$, we obtain
\[
 LN\|\xi D_k\Phi\|_0\lesssim LN\|D_k\Phi\|_0+
       \vartheta\|D_k U\|_0+\|\xi g/r\|_0 .
\]
Here only the source of the equation for $W$ has the additional weight. For a scalar divergence source, the same inner products with $t=s$ show that the additional term in $\nu e_a\|\xi D_k\phi\|_0$ is at most
\[
 C\frac{\nu e_a}{L}\sup_{\mathrm{supp}\eta}(\xi r^{s-2})
       (J+\nu\|D_k w\|_{s,\mathrm{supp}\eta})\lesssim J.
\]
Indeed, the supremum is at most $C[(N+1)d_*]^{s-2}$, and the coefficient is bounded by
\[
 C(t_0^{1/4}/d_*)^{2-s} N^{1-s/2}(N+1)^{s-2}\le C .
\]
Since $\nu e_a=\vartheta Nb_0^{-s}$, \eqref{engout:centerweak-est} also holds with $\|\xi D_k\phi\|_0$ in place of $\|D_k\phi\|_0$.

\emph{Step 2. The bound by $D_2$.} Let $\chi=\chi_1+\chi_2$ and
$d=L\|\kappa D_k\chi_1\|_0+\|\xi g/r\|_0+NL\|\chi_2/r\|_0$.
By Lemma~\ref{rw10:axenergy}, $N\|D_k\Phi\|_0\le2\|rW\|_0$ and Step~1, we have
\[
L\|rW\|_0+\vartheta\|D_k W\|_0+LN\|\xi D_k\Phi\|_0\lesssim d .
\]
Let $E_\Omega=\|\rho r\kappa S\Omega\|_s+\|\kappa^2D_k\Omega\|_s$.
We apply \eqref{engout:center-scalar} to $\chi_2$ and
\eqref{engout:centerstrongsw} to the other sources of the tangential equation, for which
\[
 \|\kappa D_k(n\Phi/\kappa^2)\|_0\lesssim \|rW\|_0/N,\qquad
 \|\kappa D_k(\nu nl W/\kappa^4)\|_0
 \lesssim\nu L\|D_k W\|_0/N^2
 \lesssim_{C_0}\sqrt{t_0}\|D_kW\|_0/N .
\]
Here the last inequality uses $\nu L^3\le C_0$. Therefore,
\[
L E_\Omega\lesssim (L/\nu)\|r\kappa\chi_2\|_s+b_0^{-s}d/\vartheta .
\]
For $D_kW$ in the $s$ weight, we have $\|D_kW\|_{s,r>b_0}\le b_0^{-s}\|D_kW\|_0$. On the remaining disk, we localize
the equation for $(A-\nu T)W$ to $r<2b_0$ (without a cutoff
if $b_0\ge1$). In the weak norm, the sources $g$ and $4in^2l\Phi/\kappa^2$ contribute at most
$C b_0^{2-s}(\|g/r\|_0/N+L\|D_k\Phi\|_0/N^2)$,
the term with $T\Omega$ contributes at most $C\nu NL\|D_k\Omega\|_s$, and,
integrating by parts once, the terms with derivatives of the cutoff contribute at most
$C\nu b_0^{-s}\|D_k W\|_0$. By Step~1 of the proof of Lemma~\ref{rw10:axweak} with $\rho=1$, we get
\[
 E_a+\beta(R+p)^{3/2}|\Phi'(1)|
 \lesssim (L/\nu)\|r\kappa\chi_2\|_s+b_0^{-s}d/\vartheta .
\]
For the wall derivative the kernel in Lemma~\ref{rw10:axweak} gives
$\sqrt p|\Phi'(1)|\lesssim\|rW\|_0$ and
$p^{3/2}|\Phi'(1)|\lesssim\|kW\|_s$. Use the latter if $p\ge R$.
If $p\le R$, then $b_0^2=N/R$ and
\[
 \beta(R+p)^{3/2}|\Phi'(1)|
 \lesssim (R/p)^{s/2}R\|rW\|_0
 \lesssim b_0^{-s}d/\vartheta .
\]
Taking $\chi_1=\chi$ and $\chi_2=0$ gives the bound by $D_2$, since
$\nu b_0^{-s}/\vartheta=t_0^{1/2-s/4}N^{-s/2}$.

\emph{Step 3. The bound by $D_0$.} We first subtract the tangential solution
with the source $\chi$, using \eqref{engout:center-scalar} and
$\nu NL\|\rho T\Omega_F/k\|_s\lesssim\|\rho Lr\kappa\chi\|_s$.
The remaining tangential source vanishes. In the poloidal equation
subtract the solution $(\phi_0,w_0)$ of Lemma~\ref{rw10:axweak} with
\[
 (A-\nu T)w_0=-g-2\nu nlT\Omega_F,\qquad T\phi_0=w_0 .
\]
The residual sources are
$g_c=4in^2l\phi_0/\kappa^2$, $\chi_1=-2in\phi_0/\kappa^2$ and
$\chi_2=2\nu nl w_0/\kappa^4$. The first two contribute at most $CL\|\xi D_k\phi_0\|_0$ to $d$, and
\[
 (L/\nu)\|r\kappa\chi_2\|_s\lesssim\|kw_0\|_s,\qquad
 b_0^{-s}NL\|\chi_2/r\|_0/\vartheta
 \lesssim_s (\nu L^3)^{(2-s)/4}N^{s/2-3}\|kw_0\|_s .
\]
Here we used $\sup_r r^s/\kappa^5\lesssim_s L^{-s}N^{s-5}$.
The remaining coefficient satisfies
\[
 \frac{L b_0^{-s}}\vartheta\|\xi D_k\phi_0\|_0
 =\frac{e_a}N\|\xi D_k\phi_0\|_0\lesssim D_0/\nu .
\]
By \eqref{engout:centerweak-est} and Step~1, the scalar contribution, including its wall slope, is bounded by $CD_0/\nu$. Applying Step~2 to the residual sources gives the bound by $D_0$.

\emph{Step 4. Existence and uniqueness.} We use the Fredholm alternative. The elliptic part of the second equation determines
$U$ by means of $T_D$, and then the first determines $W$ by means of $T_D^*$. The
remaining lower-order terms are compact by the angular term near the axis and
Rellich's theorem on annuli. By Lemma~\ref{rw10:axenergy}, the solution is unique, and therefore it exists. Together with the bounds by $D_0$ and $D_2$, this proves \eqref{engout:auxinput}.
\end{proof}

\begin{lemma}[Correction of the axial wall trace]\label{rw10:axwallcorrection}
Under the assumptions of Proposition~\ref{rw10:axcoupled}, let $(\Phi,\Omega)$ solve the physical problem with $\Phi(1)=\Phi'(1)=\Omega(1)=0$. Then
\[
 \nu E_a(\Phi,\Omega)+\nu\beta H^{-1/2}|W(1)|\le C\mathcal D(F).
\]
\end{lemma}
\begin{proof}
\emph{Step 1. The lift.} Let $\WallDistance=1-r$, $\Psi=\WallDistance^2\eta(\WallDistance/H)/2$ and $\Omega_*=0$,
where $\eta$ is a smooth cutoff equal to one near zero. Then
$T\Psi(1)=1$ and $\Psi(1)=\Psi'(1)=0$. On the support of $\Psi$, we have
$|\nabla_l^j V_*|\lesssim H^{1-j}/p$ for $j=0,1,2$,
$|(V_*)_r|\lesssim H^2$, $|A|\lesssim L\le\nu/H^2$ and
$\rho\lesssim\beta$. Therefore, the physical residual with zero pressure
satisfies $\|\rho F_*\|_Y\lesssim\nu\beta H^{-1/2}$.
For the norm of the lift, we use
$\|(T\Psi)'\|_s\lesssim H^{-1/2}$,
$\|kT\Psi\|_s\lesssim p\sqrt H$, and
$\|D_k\Psi\|_0\lesssim H^{3/2}$. If $p\le R_0$, by $H\le R_0^{-1}$ and $N\le p$, we have
\[
 pH\le p/R_0\le\beta,\qquad
 e_a H^2\le(N/R_0)^{1-s/2}
       \le(p/R_0)^{(1-s)/2}=\beta .
\]
If $p\ge R_0$, we have $pH\le1=\beta$ and
$e_aH^2\le(R_0/p)^{1+s/2}(N/p)^{1-s/2}\le1$. Therefore, $E_a(\Psi,0)\lesssim\beta H^{-1/2}$.

\emph{Step 2. The homogeneous solution.} We subtract from the lift the auxiliary solution with zero wall values for its residual. By Proposition~\ref{rw10:axcoupled}, the resulting homogeneous pair satisfies $E_a(\Phi_b,\Omega_b)\lesssim\beta H^{-1/2}$ and $W_b(1)=U_b(1)=1$. By Theorem~\ref{rw11:wall}, which uses only the homogeneous Dirichlet estimate of Proposition~\ref{rw11:forced}, we have $|\Phi_b'(1)|\ge cH$. This is the estimate of the normalized coupled layer in
\href{https://arxiv.org/pdf/1910.14245\#page=56}{Proposition~6.1 in the arXiv version} of~\cite{CWZpipe}, where the inverse length in this region is
$R_0|1-\lambda|^{1/2}+R_0^{2/3}+N+L\asymp H^{-1}$.

\emph{Step 3. The correction.} We subtract $(\Phi_D'(1)/\Phi_b'(1))(\Phi_b,\Omega_b)$ from $(\Phi_D,\Omega_D)$. By \eqref{engout:auxinput}, the coefficient is bounded by $C H^{1/2}\mathcal D(F)/(\nu\beta)$. The resulting pair satisfies $\Phi(1)=\Phi'(1)=\Omega(1)=0$, and the estimate follows.
\end{proof}

If the physical force is twice differentiable, the source $g$ can also be
written in terms of Cartesian derivatives. Expanding the curl, we have
\[
 g/r=(n/r)\operatorname{curl}_{\PlanePoint} F_h+lF_3'
  +2ln^2 F_3/(r\kappa^2)-2nL^2F_\theta/\kappa^2-il^2F_r .
\]
Here the first term is an angular derivative of the scalar horizontal
curl divided by $r$, and $|nF_3/r|$ is bounded by the first Cartesian derivatives of the axial
component. Therefore, all terms, including $L\kappa D_k\chi$, are
bounded by the modal $L^2$ norm of $\nabla_l^2 F$ (with $\xi$ in
the corresponding term). The terms with $F_r/r^2$ for $n=1$ cancel.

\subsection{The axisymmetric mode in the axial and outer-wall ranges}
\label{engout:axisymmetric}

For $n=0$, the azimuthal velocity $B=V_\theta$ satisfies a separate Dirichlet equation, and the function $\Phi$ satisfies a scalar equation with $\Phi(1)=\Phi'(1)=0$.

\begin{lemma}[Axisymmetric wall estimates]\label{rw10:axsymwall}
In the wall range of Section~\ref{engout:wall}, use $N=1$ in $p,k,h$ and let $K=\Delta_{1,l}$, $t=s-1$, $\psi=\Phi/r$ and $w=W/r$ with $\psi(1)=\psi'(1)=0$. For the data $g_1'+g_2+f$ of Lemma~\ref{rw10:walldir}, the poloidal solution satisfies \eqref{engout:wall-noslip} and
\begin{equation}\label{engout:axwall}
 \sqrt{\nu Lp}\|D_k\psi\|_t+L\sqrt{\delta p}\|\psi\|_t
 \lesssim G+\sqrt{\delta/p}\|f\|_t .
\end{equation}
For the Dirichlet solution of $(A-\nu\Delta_{1,l})B=F_\theta$ and $u=s,s-1$, we have
\[
 \nu\|\Delta_{1,l}B\|_u\lesssim
 \min(\|F_\theta\|_u,\sqrt{\delta/p}\|D_kF_\theta\|_u).
\]
\end{lemma}
\begin{proof}
\emph{Step 1. The poloidal part.} For the auxiliary problem with Dirichlet conditions, we argue as in Step~1 of the proof of Lemma~\ref{rw10:wallfourth} with
the function $b\eta/\bar A$, where now
$K^{*,t}b=z$. The coefficient of the inverse-square term in the real form is $1-t^2$,
and the bounds for $b$ and $b'$ on the outer annulus are the same. For the source $f$, we use
$L\|\WallDistance w\|_t\lesssim\|f\|_t$, which follows as in Step~2 of that proof. For the normalized homogeneous solution, we use the lift
$\psi_*=\WallDistance^2\eta(\WallDistance/h)/2$ with $K\psi_*(1)=1$, whose residual has
weak norm at most $C\nu h^{-1/2}$. The two terms with $\psi_*$ on the left-hand side of \eqref{engout:axwall} are also bounded by $C\nu h^{-1/2}$, since $ph\le1$ and $h\le\delta$.
Subtracting the auxiliary solution for the residual and using the slope estimate \eqref{engout:wall-slope} together with the lower bound for the homogeneous solution in Lemma~\ref{rw10:wallnoslip}, we obtain \eqref{engout:axwall} in the whole range.

\emph{Step 2. The swirl.} We use the real and imaginary parts of the equation and the smoothing argument of Lemma~\ref{rw10:wallspin} with the exponents $u=s,s-1$.
Here the estimates do not contain the factor $\kappa$, so that the factor $\sqrt{\delta p}$ becomes $\sqrt{\delta/p}$.
Multiplying the bounds for $u=s$ and $u=s-1$ by $1$ and $L$, respectively, we get the physical weight
$1+Lr$.
\end{proof}

For the axial region, let $d=(\nu/L)^{1/4}$, $P=d^{-2}$,
$p\asymp_{\ell_0} L$, $\beta=\min(1,(p/P)^{(1-s)/2})$ and
$\xi_0=1+(Lr+(|\lambda|^{1/2}+d)/r)^{-\sigma}$.
For $W=T_0\Phi$ with $T_0=\partial_r^2-r^{-1}\partial_r-L^2$,
the equation is
$(\nu T_0-A)W=g$ with the scalar source $g=lrF_3'-il^2r F_r$. Let
$N_0=\|\rho Lr(F_r,F_3)\|_s$,
$H_0=\|(r+L^{-1})g/r^2\|_0$.

\begin{lemma}[Axisymmetric poloidal estimate at the axial critical point]\label{rw10:axsymcentre}
In the axial range of Section~\ref{engout:center}, the regular solution of $(\nu T_0-A)W=g$, $T_0\Phi=W$, with $\Phi(1)=\Phi'(1)=0$, satisfies
\begin{equation}\label{engout:axcenter}
 \nu\|(\rho W',LW,W/r)\|_s+
 \nu d^{-s-2}\|\xi_0(\Phi',L\Phi)\|_0
 \lesssim\min(N_0,d^{2-s}H_0).
\end{equation}
\end{lemma}
\begin{proof}
\emph{Step 1. The auxiliary solution.} Let $W_D$ be the solution with $W_D(1)=0$, and let
$E(v)^2=\nu\|(v',Lv,v/r)\|_s^2+L\|rv\|_s^2$.
In the $s$ weight, the real form of $-T_0$ contains the additional positive
term $2s(1-s)\|v/r\|_s^2$. By the real and imaginary parts of the equation and
$\|v\|_s^2\le\|rv\|_s\|v/r\|_s$, we have
$E(W_D)^2\lesssim|(g,W_D)_s|$. We regularize $\rho$ as in the proof of Lemma~\ref{rw10:axscalar}. The terms with derivatives of the weight are
supported in the fixed outer annulus and contribute a small multiple of $E^2$, and
the term in which the derivative of the source is moved to the weight is bounded by $C N_0 E/\sqrt\nu$.
On the wall annulus, $L/P\lesssim\beta$, so that the weighted
bound for $\sqrt{\nu L}\|rW_D\|_s$ gives the bound for $\nu L\|W_D\|_s$. For the bound by $H_0$, we use the Cauchy--Schwarz inequality
$|(g,v)_s|\le H_0\|r^{1-s}v\|_s$ and
\[
\sqrt\nu\, r^{1-s}\le C d^{2-s}(\sqrt\nu/r+\sqrt L\, r) ,
\]
which we verify separately for $r<d$ and $r>d$. This gives the two bounds for $W_D$.

\emph{Step 2. The wall moment.} Let $M_D=\int_0^1 J W_D\,dr$ with $J=I_1(Lr)/I_1(L)$. We claim that
\[
 |M_D|\lesssim\min\big(N_0/(L d\beta),L^{-3/2}H_0\big).
\]
For the first bound, we remove $r<Cd$ and $1-r<C/P$ by cutoffs and divide $J$ by
$\lambda-r^2$ on the remaining interval. On the inner half, we have $J+r|J'|\lesssim c_Lr$ with
$c_L\lesssim(1+L)^2e^{-cL}$, and on the outer half,
$J+L^{-1}|J'|\lesssim e^{-cL(1-r)}$.
The resulting function $q$ satisfies
\[
 \|\rho^{-1}r^{s-1/2}(q',q/r,Lq)\|_{L^2(dr)}
 \lesssim c_L(1+L)d^{s-2}+\beta^{-1}(\sqrt P+\sqrt L)
 \lesssim(d\beta)^{-1}.
\]
The part near the axis is bounded by $c_L d^{s+2}\|W_D/r\|_s$, and the part near the wall by $P^{-3/2}\beta^{-1}\|\rho W_D'\|_s$. For the second bound, by the
real and imaginary parts of $(A-\nu\Delta_{1,l})w=-f$ with $w=W_D/r$ and $f=g/r$, we have
\begin{align*}
 \nu\|D_kw\|_0^2+L\|rw\|_0^2
 &\lesssim |(f,w)_0|
 \le\min\{\|f/r\|_0\|rw\|_0,\|f\|_0\|w\|_0\},\\
 Ld^2\|w\|_0^2
 &\le\sqrt{\nu L}\|rw\|_0\|D_kw\|_0\lesssim |(f,w)_0|.
\end{align*}
Thus $L\|rw\|_0\lesssim\|f/r\|_0$ and $Ld^2\|w\|_0\lesssim\|f\|_0$.
Taking the imaginary part against $(a-r^2)w$ and writing $Y=L\|(a-r^2)w\|_0$ gives
\[
 Y^2\le \|f\|_0Y+2\nu L\|w'\|_0\|rw\|_0
 \le \|f\|_0Y+C\|f\|_0^2 .
\]
Since $r^2\le |a-r^2|+C_0d^2$ for either sign of $a$,
$L\|r^2w\|_0\lesssim\|f\|_0$. Splitting the moment at $1/2$, we get
\[
 |M_D|\lesssim c_L\|rw\|_0+L^{-1/2}\|r^2w\|_0
 \lesssim (c_L+L^{-3/2})H_0\lesssim_{\ell_0}L^{-3/2}H_0 .
\]

\emph{Step 3. The homogeneous solution.} Let
$W_*=\chi(r)e^{-\Gamma(1-r)}$ with a fixed outer cutoff $\chi$ and
$\Gamma^2=L^2+il(\lambda-1)/\nu$, where
$\Re\Gamma\asymp|\Gamma|\asymp P$. Differentiating the exponential and using
$L/P^2=\nu$, we see that the $H_0$ norm of the residual is $O(\nu\sqrt P)$. The wall moment of $W_*$ is
$\Gamma^{-1}+O((1+L)P^{-2})$, and by Step~2, the correction
changes the moment by $O(L^{-3/2}\nu\sqrt P)=o(P^{-1})$. Therefore,
\[
|M_b|\gtrsim P^{-1},\qquad
\|(\rho W_b',LW_b,W_b/r)\|_s\lesssim\beta\sqrt P .
\]
If $T_0\phi=w$ with zero wall value, then
$L\|\xi_0(\phi',L\phi)\|_0\lesssim\|w\|_0$.
Indeed, with $\ScaledRadius=Lr$, we take the inner products of the rescaled equation with $\phi$ in
$\ScaledRadius\,d\ScaledRadius$ and in $\ScaledRadius^{1-2\sigma}d\ScaledRadius$, where the second one contains the positive
inverse-square term with the coefficient $2\sigma(1-\sigma)$, and we use
$\xi_0\le1+\ScaledRadius^{-\sigma}$. On $\ScaledRadius<1$, the source in $\ScaledRadius\,d\ScaledRadius$ is paired
with $\phi/\ScaledRadius$ in the second weight, using $\ScaledRadius^{1-\sigma}\le1$.
For the lift, the source is supported in the wall collar, where
$|\phi(r)|\lesssim\sqrt{1-r}\|\phi'\|_{0,r>1/2}$. Therefore, the corresponding function $\phi$ satisfies $\|\xi_0(\phi',L\phi)\|_0\le C P^{-3/2}$.
The correction of the lift satisfies the same bound, since its norm is at most $C\nu\sqrt P/L=C P^{-3/2}$.
With $W=W_D-M_DW_b/M_b$, we obtain both bounds for $W$ and the bound for $\Phi$ by $d^{2-s}H_0$.

\emph{Step 4. The bound for $\Phi$ by $N_0$.} By density take $G=(G_1,G_2)$ smooth and compactly supported in $(0,1)$ with $\|G\|_0=1$. Let $z$ be the regular solution of
\[
 -T_0^*z=-(\xi_0G_1)'-\xi_0G_1/r+L\xi_0G_2,\qquad z(1)=0,
 \quad T_0^*=\partial_r^2+3r^{-1}\partial_r-L^2 .
\]
In the variable $\ScaledRadius=Lr$, let $b=Ld$, $\widetilde G=G(\ScaledRadius/L)/L$,
$h=I_1(\ScaledRadius)/\ScaledRadius$ and $j=[K_1(\ScaledRadius)-c I_1(\ScaledRadius)]/\ScaledRadius$ with
$c=K_1(L)/I_1(L)$. By Green's formula and
$hj'-h'j=-\ScaledRadius^{-3}$, $z(\ScaledRadius)$ is the sum of $j(\ScaledRadius)$ times an integral over $(0,\ScaledRadius)$ with the factors
$t^3h'+2t^2h$ and $t^3h$, and $h(\ScaledRadius)$ times an integral over $(\ScaledRadius,L)$ with the same factors with $j$ in place of $h$. For $t<1$, the first two factors are $O(t^2)$, and for the last two, we have
$t^3j'+2t^2j=-t^2(K_0+cI_0)$ and $t^3j=O(t)$.
Using $\xi_0\le1+(\ScaledRadius/b)^\sigma$ in the first integral and
$\xi_0\le1+\ScaledRadius^{-\sigma}$ in the second, we get
\[
 |z(\ScaledRadius)|\lesssim1+(\ScaledRadius/b)^\sigma,\quad
 |z_{\ScaledRadius}(\ScaledRadius)|\lesssim|\xi_0\widetilde G_1(\ScaledRadius)|+
                         \ScaledRadius^{-1}(1+(\ScaledRadius/b)^\sigma)
 \qquad(0<\ScaledRadius<\min(1,L)).
\]
On $\ScaledRadius>\min(1,\ell_0/4)$, the $L^2(\ScaledRadius\,d\ScaledRadius)$ norm of $(z,z_{\ScaledRadius})$ is bounded.
Indeed, we split the source at half of this endpoint. The inner part gives
the decaying kernel times a bounded number, and the outer part is the divergence of a function in
$L^2$, for which the inner product of the adjoint equation with $z$ controls the
gradient, the mass and a nonnegative trace at the axis.

Let $q=\chi(r)r\bar z/(\lambda-r^2)$, where the cutoff $\chi$ removes $r<Cd$. Then
\[
 \sup_{r<Cd}|z(r)|+
 d^{2-s}\|\rho^{-1}r^{s-1/2}(q',q/r,Lq)\|_{L^2(dr)}\lesssim1.
\]
Indeed, the main squared integral on $b\lesssim \ScaledRadius<1$ is bounded by
$C\int_b^1\ScaledRadius^{2s-5}(1+(\ScaledRadius/b)^\sigma)^2d\ScaledRadius\lesssim b^{2s-4}$,
the term with $\widetilde G_1$ is bounded by the same coefficient
in $\ScaledRadius\,d\ScaledRadius$, and the wall contribution is bounded by $C\beta^{-1}\lesssim d^{s-2}$.
The part of $(W,z)_0$ near the axis is bounded by $Cd^{s+2}\|W/r\|_s$. For the remaining part, we use the
equation for $W$ and integrate the viscous term and the divergence source by parts once, where
$q(1)=0$. Since $Ld^4=\nu$, we get
$|(W,z)_0|\lesssim d^{s-2}N_0/L$. Taking the supremum over $G$, we obtain \eqref{engout:axcenter}.
\end{proof}

\begin{lemma}[Axisymmetric swirl at the axial critical point]\label{rw10:axsymswirl}
In the same axial range, let $(A-\nu\Delta_{1,l})B=F_\theta$ with $B(1)=0$.
Let $\rho=\min\{1,\beta[1+P(1-r)]\}$, $A_r=1+Lr$, $h=F_\theta/r$
and $H=\|\xi_0 A_r(h',Lh)\|_0$. Then
\begin{align*}
 \nu\Big(\|\rho A_r\Delta_{1,l}B\|_s+
      \|A_r^2(\partial_r,L)(B/r)\|_s\Big)
   \lesssim \min\big(\|\rho A_rF_\theta\|_s,d^{2-s}H\big).
\end{align*}
\end{lemma}
\begin{proof}
\emph{Step 1. The bound by $F_\theta$.} The proof of Lemma~\ref{rw10:axscalar} applies to $\Delta_{1,l}$ with both exponents $s$ and $s-1$,
where the coefficient of the inverse-square term in the real form is
$1-s^2$ or $1-(s-1)^2$, respectively, and the terms with derivatives of $\rho$ are the same.
This gives $\nu\|\rho A_r\Delta_{1,l}B\|_s\lesssim\|\rho A_r F_\theta\|_s$.

For the first derivatives of $B/r$ on the inner half, we use
$(r^3(B/r)')'=r^2(\Delta_{1,l}B+L^2 B)$ and the weighted Hardy inequality.
For $Lr\le2$, the operator
$u\mapsto r^{-3}\int_0^r t^2u(t)dt=\int_0^1 t^2u(rt)dt$ is bounded in $L^2_s$ by
Minkowski's inequality, and
the term $L B/r$ is bounded by the elliptic energy with the exponent $s$.
More precisely, for $j=s,s-1$ the real form and the wall Hardy inequality give
\begin{align*}
 \|D_k B\|_j^2 &\lesssim_s
 \|\rho\Delta_{1,l} B\|_j\|B/\rho\|_j,\\
 \|B/\rho\|_j&\lesssim\|B\|_j+
 p^{-1}\|B/(1-r)\|_{j,r>1/2}\lesssim L^{-1}\|D_k B\|_j .
\end{align*}
Here $k^2=r^{-2}+L^2$, $\rho=1$ on the inner half and
$\beta P\gtrsim p$ for small $\nu$. Adding the resulting estimates with
coefficients $1,L$ gives $L\|A_r D_k B\|_s\lesssim\|\rho A_r\Delta_{1,l}B\|_s$.
On $Lr\ge1$, $A_r^2/r\le 2LA_r$, so this controls both first-order terms there.
The same comparison holds with a constant depending on $\ell_0$ on $r\ge1/2$.
For $r\le1/2$ and $Lr\le1$, the preceding integral formula uses only
$t\le r$, where $\rho=1$, and $L^2\|B\|_s\le L\|D_k B\|_s$.
Therefore, we obtain
\[
 \nu\big(\|\rho A_r\Delta_{1,l}B\|_s+
             \|A_r^2(\partial_r,L)(B/r)\|_s\big)
 \lesssim \|\rho A_r F_\theta\|_s .
\]

\emph{Step 2. The axis.} Let $a_*=|\lambda|^{1/2}+d$ and $r_0=\min(1,L^{-1})$.
By averaging, $|h(t)|\lesssim H/(Lr_0)$ for some $t\in[r_0/2,r_0]$.
For $a_*<r_0$ we have
\[
 \int_{a_*}^{r_0}\frac{dr}{r\xi_0^2}
 \lesssim_\sigma\int_{a_*}^{r_0}
 \big((Lr)^{2\sigma}+(a_*/r)^{2\sigma}\big)\frac{dr}{r}
 \lesssim_\sigma1.
\]
Below $a_*$ we use $\xi_0\ge1$. Integrating $h'$ from $t$ and using
the Cauchy--Schwarz inequality gives
\[
|h(r)|\lesssim H(1+\log_+(a_*/r))^{1/2}\qquad(Lr\lesssim1),
\]
where $Lr_0\ge\min(1,\ell_0)$. Fix $M$ large depending on $C_0$.
Since $-L^{-2}\le\Re\lambda\le C_0d^2$ and $|\Im\lambda|\le\epsilon d^2$,
$a_*>Md$ implies $-\Re\lambda\asymp a_*^2$. Choose
\[
 r_c=C_1\begin{cases}d,&a_*\le Md,\\ d^2/a_*,&a_*>Md,\end{cases}
 \qquad C_1\gg M .
\]
Since $Ld\le C_0^{1/4}$, we have $Lr_c\lesssim1$. For a smooth cutoff
$\chi_0$ equal to one on $r\le r_c$ and supported in $r<2r_c$,
\[
 \|\rho A_r\chi_0 F_\theta\|_s
 \lesssim r_c^{2-s}(1+\log_+(a_*/r_c))^{1/2}H\lesssim d^{2-s}H .
\]
In the second case the last inequality uses
$\sup_{t\ge1} t^{s-2}(1+2\log t)^{1/2}<\infty$ with $t=a_*/d$.

\emph{Step 3. The exterior annuli.} Write $1-\chi_0=\sum_X\chi_X$ with
dyadic $X\gtrsim r_c$, $r\asymp X$ on $\operatorname{supp}\chi_X$,
$|\chi_X'|\lesssim X^{-1}$ and bounded overlap. We take the outermost
annulus at $X=1$. On slightly enlarged annuli $I_X$, put
\[
 d_X=(a_*^2+X^2)^{1/2},\quad h_X=d^2/d_X,\quad b_X=1+LX,\quad
 D_X=\|(h',Lh,h/X)\|_{0,I_X}.
\]
In the first case $r\gg a_*$ and in the second $-\Re\lambda\asymp a_*^2$.
Thus $|\partial_r^j A^{-1}|\lesssim (Ld_X^2)^{-1}X^{-j}$ for $0\le j\le2$.
Moreover $h_X\ll X$ and $Lh_X\lesssim1$. Smooth $\chi_X h$ at scale $h_X$
to obtain $u_X$, using reflection at the wall before convolution. Since
$r\asymp X$ on $I_X$, the one-dimensional convolution estimates give
\[
 h_X^{-1}\|u_X-\chi_Xh\|_0+\|(u_X',Lu_X,u_X/X)\|_0
 +h_X\|u_X''\|_0\lesssim D_X .
\]
Let $B_X=r u_X/A$ on $I_X$, extended by zero, and
$\mathcal P=A-\nu\Delta_{1,l}$. Then
\[
 \mathcal P B_X-\chi_X F_\theta
 =r(u_X-\chi_X h)-\nu r(\partial_r^2+3r^{-1}\partial_r-L^2)(u_X/A).
\]
Write $\mathcal E(B)$ for the left-hand side of the lemma. Since
$\nu/(Ld_X^2)=h_X^2$ and $h_X b_X/X\lesssim1$, it follows that
\begin{align*}
 \|\rho A_r(\mathcal P B_X-\chi_XF_\theta)\|_s+\mathcal E(B_X)
 &\lesssim (h_X X^{1-s} b_X+h_X^2 X^{-s} b_X^2)D_X\\
 &\lesssim h_X X^{1-s} b_X D_X .
\end{align*}
For $LX\ge1$, we have $|h|/X\le L|h|$. Otherwise Step~2 applies.
Thus $b_XD_X\lesssim H(1+\log_+(a_*/X))^{1/2}$, and
\[
 \frac{h_X X^{1-s}}{d^{2-s}}
 \lesssim (d/a_*)^s
 \begin{cases}
 (X/a_*)^{1-s},&X\le a_*,\\
 (a_*/X)^s,&X\ge a_* .
 \end{cases}
\]
Both geometric series converge even with the logarithmic factor.

\emph{Step 4. The wall trace.} Put $B_{\rm app}=\sum_X B_X$.
On a fixed wall annulus, $p\asymp A_r$ and the one-dimensional
trace inequality gives $\|h\|_\infty\lesssim H/(p\sqrt L)$.
Since $|A(1)|\gtrsim L$, we have $|B_{\rm app}(1)|\lesssim H/(Lp\sqrt L)$.
Let $B_b=B_{\rm app}(1)\zeta((1-r)/h_1)$ with $\zeta(0)=1$ and
$\zeta$ supported in $[0,1)$. Here $h_1=d^2/(1+a_*^2)^{1/2}\asymp_{\ell_0}d^2$.
On this collar $\rho\lesssim\beta$, and $p h_1\lesssim\beta$. Therefore
\begin{align*}
 \|\rho A_r\mathcal P B_b\|_s+\mathcal E(B_b)
 &\lesssim(\beta pL\sqrt{h_1}+\nu p^2 h_1^{-1/2})|B_{\rm app}(1)|\\
 &\lesssim \beta d L^{-1/2}H\lesssim d^{2-s}H .
\end{align*}
Now $B-B_{\rm app}+B_b$ has zero wall value and source
$\chi_0F_\theta-\sum_X(\mathcal P B_X-\chi_X F_\theta)+\mathcal P B_b$.
Applying Step~1 to this difference proves $\mathcal E(B)\lesssim d^{2-s}H$.
The identity $(F_\theta/r)'=(F_\theta'-F_\theta/r)/r$ bounds $H$ by the corresponding weighted Cartesian second derivatives.
\end{proof}

We now combine the regions. In region I, Proposition~\ref{rw10:leftphys} gives the bounds for the velocity Hessian and the pressure gradient. In region II, Proposition~\ref{rw10:axcoupled} and Lemma~\ref{rw10:axwallcorrection} give the coupled estimate for $N\ge1$. In region IV, the corresponding bounds follow from Proposition~\ref{rw10:wallphys} and Corollary~\ref{rw10:wallsmoothphys}. By Lemma~\ref{rw10:axisorder}, we recover the two horizontal Cartesian components, including order zero. For $n=0$, we apply Lemmas~\ref{rw10:axsymwall}--\ref{rw10:axsymswirl} and the identities
\[
 (\Delta_l V)_r=i W/r,\qquad
 (\Delta_l V)_\theta=\Delta_{1,l}B,\qquad
 lr(\Delta_l V)_3=-W'.
\]
The bounds for the Hessian and the pressure then follow from the Dirichlet and Neumann estimates of Section~\ref{engrec:section}.

\section[Wall moments and no slip]{Wall moments and the no-slip correction}\label{eng:wallassembly}
The no-slip correction is a homogeneous solution with unit wall
vorticity, and its coefficient is determined by the wall derivative
of the potential. In this section, we prove that this derivative is bounded from below by the length scale of the wall layer.
\subsection{The wall slope of the coupled homogeneous solution}
\label{engwk:sec}
Let $N=|n|\ge1$, $L=|l|\ge\ell_0$, $\tau=\nu/L$, $p=(N^2+L^2)^{1/2}$,
$\kappa^2=N^2+L^2r^2$, $k=\kappa/r$ and
\[
 \Delta_{n,l}=\partial_r^2+r^{-1}\partial_r-k^2,\qquad
 T=\Delta_{n,l}-2rL^2\kappa^{-2}\partial_r,
 \qquad A=p+\tau^{-1/3}+\sqrt{|\lambda-1|/\tau}.
\]
The length of the wall layer is found as follows. Let $\WallDistance=1-r$. At the wall, the tangential
diffusion is of size $\nu p^2$, the constant part of the potential is of size
$L|\lambda-1|$, and its variation in a collar of width $h$ is at most
$2Lh$. Balancing each of them with the radial diffusion $\nu/h^2$, we get
\[
 A^{-1}\asymp\min\{p^{-1},\tau^{1/3},(\tau/|\lambda-1|)^{1/2}\}.
\]
Here the last length is omitted if $\lambda=1$. With $h=A^{-1}$, we have
$\nu p^2+L|\lambda-1|+2Lh\le4\nu/h^2$.
Unless indicated otherwise, we take norms in $L^2(r\,dr)$ and write $T^*$
for the formal adjoint in this measure. For $L^2$ data, regularity at the
axis means finite Dirichlet energy there,
$\int_0^{1/2}(|v'|^2+k^2|v|^2)r\,dr<\infty$.
In particular the singular branch $r^{-N}$ is excluded.
Complex conjugation replaces $(l,\lambda)$ by $(-l,\bar\lambda)$,
so we may assume $l=L$.
For $|\Im\lambda|\le\epsilon\sqrt\tau$, we consider
\begin{equation}\label{engwk:sys}
 \begin{aligned}
 -\nu(2\Delta_{n,l} U-T^*W)+il(\lambda-r^2)U&=G_1,\\
 -\nu TU+il(\lambda-r^2)W+4in^2l\kappa^{-2}\phi&=G_2,
 \qquad T\phi=W .
 \end{aligned}
\end{equation}

\begin{theorem}[Wall derivative of the homogeneous coupled solution]\label{rw11:wall}
For every $\ell_0>0$ there exist $\epsilon,\nu_0,c>0$ such that, if
$0<\nu\le\nu_0$, $L\ge\ell_0$, $N\ge1$ and
$|\Im\lambda|\le\epsilon\sqrt{\nu/L}$, system \eqref{engwk:sys} has a unique regular solution with
\[
 (G_1,G_2)=0,\qquad (\phi,W,U)(1)=(0,1,1).
\]
Its wall derivative satisfies $|\phi'(1)|\ge cA^{-1}$.
\end{theorem}
In the velocity variables, $U=W-2nl\Omega$, so that the boundary conditions are $\phi(1)=\Omega(1)=0$ and $W(1)=1$.
After subtracting the scalar approximation, the error has zero wall data, and we estimate it by the following proposition.
\begin{proposition}[Resolvent estimate with three homogeneous boundary conditions]\label{rw11:forced}
Under the assumptions of Theorem~\ref{rw11:wall}, for every
$(G_1,G_2)\in L^2((0,1),r\,dr)^2$, system~\eqref{engwk:sys} has a unique regular solution with $\phi(1)=W(1)=U(1)=0$. This solution satisfies
\begin{equation}\label{engwk:forced}
 B\|(W,U)\|+N^2 L^{1/2} B^{1/2}p^{-5/2}\|\phi'\|
 \le C\|(G_1,G_2)\|,\qquad B=(\nu NL)^{1/2}+(\nu |\lambda|L^2)^{1/3} .
\end{equation}
\end{proposition}
We prove Proposition~\ref{rw11:forced} in Section~\ref{engwf:sec}. The same estimate appears in Proposition~4.2 of \cite{CWZpipe}. For the limiting Airy profile, we use the lower bound for the wall moment in Corollary~\ref{node:airy-laplace}, which follows from the estimate for the logarithmic derivative in Proposition~\ref{rw25:airy}. The strict decrease of the Airy primitive also appears in Lemmas~5.1--5.2 of \cite{CWZcouette}.

\begin{lemma}[Dirichlet estimate on a subdisk]\label{rw11:disk}
Let $1/2\le s\le1$, $\xi=\Re\lambda$,
$R^2=\min(s^2,\max(0,\xi))$ and
\[
 \eta^3(R+\eta)=\tau,\qquad \Gamma=\nu/\eta^2,\qquad
 D_s=\nu p^2+\Gamma+L|\xi|\mathbf{1}_{|\xi|>3}.
\]
For every $g\in L^2((0,s),r\,dr)$, there is a unique regular solution $v$ of
$(-\nu T+il(\lambda-r^2))v=g$ with $v(s)=0$, and it satisfies
$D_s\|v\|_{L^2((0,s),r\,dr)}\le C\|g\|_{L^2((0,s),r\,dr)}$.
\end{lemma}
\begin{proof}
\emph{Step 1. The elliptic form.} Let $V=\|v\|$, $E=\|(v',kv)\|$ on $(0,s)$,
$\vartheta=L^2r^2/\kappa^2$ and $b_1=\kappa'/\kappa=\vartheta/r$.
Integrating by parts in $r\,dr$ and using $v(s)=0$ and the regularity at zero, we have
\begin{align*}
 -(Tv,v)&=\|v'\|^2+\|kv\|^2+2\int_0^s b_1 v'\bar v\,r\,dr,\\
 \frac{|b_1|}{k}
 &=\frac{\vartheta\sqrt{1-\vartheta}}{N}
 \le\frac{2}{3\sqrt3\,N}=:\sigma_N<1,\\
 2\left|\int_0^s b_1v'\bar v\,r\,dr\right|
 &\le 2\sigma_N\|v'\|\|kv\|\le\sigma_N E^2 .
\end{align*}
Therefore, $-\Re(Tv,v)\ge(1-\sigma_N)E^2$ and
$|\Im(Tv,v)|\le\sigma_N E^2$. Taking the real part of the inner product of the equation with $v$, we get
$\nu(1-\sigma_N)E^2\le\|g\|V+L|\Im\lambda|V^2$.

\emph{Step 2. The bound for $V$.} We take the imaginary part of the inner product with $v$ times a smooth function which equals the sign of $\xi-r^2$ outside
$|r-R|<\eta$ and has slope at most $C/\eta$. This gives
\[
 \Gamma\|v\|_{|r-R|>2\eta}^2
 \lesssim \|g\|V+\nu E^2+\nu\eta^{-1}EV .
\]
If $\xi-r^2$ has no zero in $(0,s)$, we use its constant sign.
For $R>8\eta$, integrating $v'$ from the points of $(R-4\eta,R-2\eta)$, we get
\[
 \|v\|_{|r-R|<2\eta}^2
 \le C\|v\|_{R-4\eta<r<R-2\eta}^2+C\eta^2E^2 ,
\]
since the weights on the adjacent intervals are comparable. For $R\le8\eta$, we
use $k\gtrsim\eta^{-1}$ on the inner interval. In both cases, by
$\Gamma\eta^2=\nu$ and Young's inequality, we obtain
\[
 \Gamma V^2\lesssim\|g\|V+\nu E^2,\qquad
 \nu E^2\lesssim\|g\|V+\epsilon\sqrt{\nu L}\,V^2 .
\]
Since $\Gamma\ge\sqrt{\nu L}$, taking $\epsilon$ small and
using $pV\le E$, we get $(\nu p^2+\Gamma)V\lesssim\|g\|$.
If $|\xi|>3$, taking the imaginary part with the constant sign of
$\xi-r^2$, we also have $L|\xi|V^2\lesssim\|g\|V+\nu E^2\lesssim\|g\|V$.
For fixed parameters, the Dirichlet diffusion operator has compact resolvent. By the estimate, the solution is unique, and by the Fredholm alternative, it exists.
\end{proof}

Let $u$ be the regular solution of $(-\nu T+il(\lambda-r^2))u=0$ with $u(1)=1$. For $1/2\le s\le1$, let $A_s=p+\tau^{-1/3}+\sqrt{|\lambda-s^2|/\tau}$.

\begin{lemma}[Cumulative mass of the scalar layer]\label{rw11:mass}
Uniformly in $1/2\le s\le1$, we have
\begin{equation}\label{engwk:subdisk}
 M(s):=\int_0^s |u|^2 r\,dr\le C |u(s)|^2/A_s .
\end{equation}
In particular, $M(1-y)\le CA^{-1}e^{-cAy}$ for $0\le y\le1/2$, and for all $j\ge0$,
\begin{equation}\label{engwk:moments}
 \|(1-r)^j u\|\lesssim_j A^{-j-1/2},\qquad
 \|u\|_{r<1/2}\lesssim A^{-1/2}e^{-cA} .
\end{equation}
\end{lemma}
\begin{proof}
\emph{Step 1. The lift on a subdisk.} We choose the root with positive real part of
\[
 \gamma_s^2=k(s)^2+i(\lambda-s^2)/\tau+
           \tau^{-2/3}\mathbf1_{|\xi-s^2|<1/16} .
\]
Then $\Re\gamma_s\asymp|\gamma_s|\asymp A_s$ for all sufficiently small $\tau$.
Indeed, for $|\xi-s^2|<1/16$, the last term is larger than $|\Im\lambda|/\tau$, and otherwise the
imaginary part of $\gamma_s^2$ is of size at least $1/(16\tau)$. Let $v_*=\chi(r/s)e^{-\gamma_s(s-r)}$,
where $\chi=1$ on $[3/4,1]$ and $\chi=0$ on $[0,1/2]$. Its norm is $O(A_s^{-1/2})$.
Let $\ell_r=s-r$, $c_T=r^{-1}-2rL^2/\kappa^2$,
$I_s=\mathbf1_{|\xi-s^2|<1/16}$ and $\mathcal L=-\nu T+iL(\lambda-r^2)$. Where $\chi=1$, we have
\begin{align*}
 e^{\gamma_s \ell_r}\mathcal L(e^{-\gamma_s \ell_r})
  &=\nu[k(r)^2-k(s)^2]-\nu c_T(r)\gamma_s
     +iL(s^2-r^2)-\nu\tau^{-2/3}I_s,\\
 |k(r)^2-k(s)^2|&=N^2(r^{-2}-s^{-2})\le C p^2\ell_r,\qquad |s^2-r^2|\le2\ell_r .
\end{align*}
For $m=0,1$, integrating $\ell_r^{2m}e^{-2\Re\gamma_s \ell_r}$, we get
$\|\ell_r^m e^{-\gamma_s \ell_r}\|_{r>s/2}\lesssim_m A_s^{-m-1/2}$.
The derivatives of the cutoff are supported in $\ell_r\ge s/4$. Therefore,
\[
 \|(-\nu T+il(\lambda-r^2))v_*\|
 \le C A_s^{-1/2}
  \left(\nu A_s+\frac{\nu p^2}{A_s}+\frac L{A_s}
                     +L\tau^{1/3}I_s\right).
\]
The bracket is $O(D_s)$ with $D_s$ from Lemma~\ref{rw11:disk}. Indeed, for $|\xi-s^2|<1/16$, we have $R\gtrsim1$ and
$\Gamma\gtrsim L\tau^{1/3}$, while otherwise $A_s\gtrsim\tau^{-1/2}$.
For bounded $\xi$, we have $\nu A_s\lesssim\nu p^2+L\sqrt\tau$, and for $|\xi|>3$, we use the additional term $L|\xi|$ in $D_s$. Applying Lemma~\ref{rw11:disk} to the residual and subtracting the result from the lift, we obtain the solution on $(0,s)$ with boundary value one at $s$, and its norm is $O(A_s^{-1/2})$. By uniqueness, $u$ is $u(s)$ times this solution on $(0,s)$, and \eqref{engwk:subdisk} follows uniformly in $s$.

\emph{Step 2. The exponential bound.} By \eqref{engwk:subdisk}, $M'(s)=s|u(s)|^2\ge cA_s M(s)$. Therefore,
\[
 M(1-y)\le M(1)\exp\!\left(-c\int_{1-y}^1 A_s\,ds\right).
\]
For $y\le|\lambda-1|/4$, the term $\sqrt{|\lambda-s^2|/\tau}$ in $A_s$ is comparable to its value at $s=1$. For $y>|\lambda-1|/4$, integrating in $s^2$, we get $\int_{1-y}^1|\lambda-s^2|^{1/2}ds\ge c y^{3/2}\ge c' y|\lambda-1|^{1/2}$. Therefore, the integral of $A_s$ is at least $cAy$. Summing over intervals of length $A^{-1}$, we obtain \eqref{engwk:moments}.
\end{proof}

\begin{lemma}[Laplace moment of the limiting Airy profile]\label{rw11:limit}
Let $\alpha,q,c\ge0$, $b\in\mathbb R$, with $\alpha^2+q+|b|+c>0$.
The square-integrable solution of
\[
 -v''+\{\alpha^2+q+i(b+cy)\}v=0,\quad y>0,\qquad v(0)=1,
\]
is unique and satisfies $\int_0^\infty e^{-\alpha y}v(y)\,dy\ne0$.
\end{lemma}
\begin{proof}
If $c=0$, then $\alpha^2+q+ib$ is nonzero and has nonnegative real part.
With $\zeta^2=\alpha^2+q+ib$ and $\Re\zeta>0$, square integrability
excludes the growing exponential. Thus
\[
 v(y)=e^{-\zeta y},\qquad
 \int_0^\infty e^{-\alpha y}v(y)\,dy=(\alpha+\zeta)^{-1}\ne0 .
\]
For $c>0$, let
\[
 a=e^{i\pi/6},\quad z=(b-i(\alpha^2+q))c^{-2/3},\quad d=c^{1/3},\quad
 v_{\mathrm A}(y)=\operatorname{Ai}(a(z+dy)).
\]
By the Airy equation, we have
\[
 v_{\mathrm A}''=a^3d^2(z+dy)v_{\mathrm A}=[\alpha^2+q+i(b+cy)]v_{\mathrm A}.
\]
By Lemmas~\ref{detailD:gauss} and~\ref{rw25:quotient}, $\operatorname{Ai}$ decays along this ray
and $v_{\mathrm A}(0)\ne0$, so that $v=v_{\mathrm A}/v_{\mathrm A}(0)$ is the
normalized $L^2$ solution. For the uniqueness, let $w$ be an $L^2$ solution
with $w(0)=0$. We choose a
real cutoff $\chi_R$ equal to one on $[0,R]$ and supported on $[0,2R]$ with
$|\chi_R'|\le C/R$. Taking the inner product of the equation with $\chi_R^2w$, we get
\begin{align*}
 \int\chi_R^2\bigl(|w'|^2+(\alpha^2+q)|w|^2\bigr)\,dy
 &=-2\Re\int \chi_R\chi_R' w'\bar w\,dy\\
 &\le \tfrac12\int\chi_R^2|w'|^2\,dy
         +2\int_R^{2R}|\chi_R'|^2|w|^2\,dy .
\end{align*}
Letting $R\to\infty$, we get $w'=0$, and therefore $w=0$. In the notation
of Corollary~\ref{node:airy-laplace}, the rotation is $a$ and the
Laplace parameter is $\sigma=\alpha$. Since $\Im z=-(\alpha^2+q)/d^2\le0$,
\[
 \left|\int_0^\infty e^{-\alpha y}v(y)\,dy\right|
 =|M_\alpha(z,d)|
 \ge\frac{\kappa |P(z)|}{(\alpha+\kappa d)|\operatorname{Ai}(az)|}>0 .
\]
When $\alpha=0$, the integral is exactly $P(z)/(d\operatorname{Ai}(az))$.
\end{proof}

\begin{lemma}[Scalar wall slope]\label{rw11:scalar}
The regular solution of $T\phi_0=u$ with $\phi_0(1)=0$ satisfies $|\phi_0'(1)|\ge c/A$ for all sufficiently small $\nu$.
\end{lemma}
\begin{proof}
\emph{Step 1. The integral formula.} Let $H$ be the regular solution of
$TH=0$ with $H(1)=1$. By the maximum principle, $0\le H\le1$. By Green's identity
in the measure $r\,dr/\kappa^2$, we have
\begin{equation}\label{engwk:green}
 \phi_0'(1)=\int_0^1 u(r)H(r)\frac{p^2 r}{\kappa^2}\,dr .
\end{equation}
Here $H$ is positive but $u$ is complex, so that the integral could be small by cancellation. We argue by contradiction.

\emph{Step 2. The rescaled limit.}
Suppose that there is a sequence $\nu_j\to0$ with $A_j|\phi_{0,j}'(1)|\to0$.
Let $y=A_j(1-r)$. Passing to a subsequence, we have the limits
\[
 \alpha=\lim p/A,\qquad b=\lim(\Re\lambda-1)/(\tau A^2),
 \qquad c=\lim 2/(\tau A^3).
\]
These numbers are bounded, $\alpha,c\ge0$, and
$\alpha+\sqrt{|b|}+(c/2)^{1/3}=1$, since
$|\Im\lambda|/(\tau A^2)\lesssim\epsilon\tau^{1/6}$.
Let $r_j=1-y/A_j$, $v_j(y)=u_j(r_j)$, $h_j(y)=H_j(r_j)$ and
$c_T(r)=1/r-2rL^2/\kappa^2$. Omitting the subscript $j$ of the
coefficients, we have the rescaled equations on $0\le y\le B$,
\begin{align*}
 -v_j''+\frac{c_T(r_j)}{A}v_j'
 +\left(\frac{k(r_j)^2}{A^2}
        +i\frac{\lambda-1+2y/A-y^2/A^2}{\tau A^2}\right)v_j&=0,\\
 -h_j''+\frac{c_T(r_j)}{A}h_j'+\frac{k(r_j)^2}{A^2}h_j&=0 .
\end{align*}
On this fixed interval, $|c_T(r_j)|\le C_B$ for all large $j$, and
\[
 \frac{|k(r_j)^2-p^2|}{A^2}
   =\frac{N^2}{A^2}|r_j^{-2}-1|\le C_B/A,\qquad
 \frac{y^2}{\tau A^4}\le B^2/A
\]
because $A\ge p$ and $\tau A^3\ge1$. The rescaled $L^2$ norms are
bounded by \eqref{engwk:subdisk} and $0\le H\le1$. Therefore, for $f=v_j,h_j$, we have
\[
\|f''\|_{2,[0,B]}\le C_B\|f\|_{2,[0,B]}+C_B A^{-1}\|f'\|_{2,[0,B]} .
\]
By the interpolation inequality on the interval, $\|f'\|_2$ is bounded by
$C_B(\|f''\|_2+\|f\|_2)$, and for large $A$, we get
the compactness in $C^1([0,B])$.
Passing to a diagonal subsequence, we get local convergence on $[0,\infty)$.
The limit $h$ of $h_j$ is bounded and satisfies $h(0)=1$ and $h''=\alpha^2 h$, so that
$h(y)=e^{-\alpha y}$, including $h\equiv1$ if $\alpha=0$.
For every fixed $B$ and all $A_j\ge2B$, \eqref{engwk:subdisk} gives
\[
 \int_0^B |v_j(y)|^2\,dy\le 2 A_j M_j(1)\le C .
\]
Letting $j\to\infty$ and then $B\to\infty$ shows that the limit $v$ is the square-integrable solution of
\[
 -v''+[\alpha^2+i(b+cy)]v=0,\qquad v(0)=1.
\]

\emph{Step 3. The limit of the wall derivative.} By the bound for $M(1-y)$ in Lemma~\ref{rw11:mass}, the mass of $u$ decays exponentially on
the rescaled unit intervals up to $r=1/2$. In \eqref{engwk:green}, the factor
$p^2r/\kappa^2$ is uniformly bounded there and tends to one for fixed $y$.
For fixed $B>0$, we get
\begin{align*}
 A\phi_0'(1)&=\int_0^B u(1-y/A)H(1-y/A)
       \frac{p^2(1-y/A)}{\kappa(1-y/A)^2}\,dy+\mathcal R_{A,B},\\
 |\mathcal R_{A,B}|&\le C\sum_{m\ge\lfloor B\rfloor}e^{-c m}
            + C A^{1/2}p^2N^{-2}e^{-c_1 A}.
\end{align*}
Here the sum follows from the Cauchy--Schwarz inequality and \eqref{engwk:subdisk} on the rescaled unit
intervals in $r\ge1/2$. Letting first $A\to\infty$ along the subsequence
and then $B\to\infty$, we get $0=\int_0^\infty e^{-\alpha y}v(y)\,dy$.
The normalization of $(\alpha,b,c)$ excludes $\alpha=b=c=0$.
Lemma~\ref{rw11:limit} with $q=0$ therefore gives a contradiction.
If $c=0$ in the limit, we use the constant-coefficient solution in that lemma.
No uniform Airy estimate as $c\downarrow0$ is needed.
\end{proof}

\begin{lemma}[Residual of the scalar lift]\label{rw11:residual}
Let $(U_e,W_e,\phi_e)$ be the difference between the normalized coupled solution and $(u,u,\phi_0)$. Its three boundary values vanish, and it satisfies \eqref{engwk:sys} with
\[
 \|G_1\|\le C\nu N^2 L^2p^{-4}A^{-1/2},
 \qquad \|G_2\|\le C N^2L p^{-5/2}A^{-2}.
\]
\end{lemma}
\begin{proof}
\emph{Step 1. The sources.} Let $T_D^{-1}$ denote the inverse of $T$ with zero
Dirichlet value and regularity at the axis, so that $\phi_0=T_D^{-1}u$. The difference
satisfies \eqref{engwk:sys} with
\[
 G_1=\nu(2\Delta_{n,l}-T-T^*)u=-4\nu N^2L^2\kappa^{-4}u,\qquad
 G_2=-4in^2l\kappa^{-2}\phi_0 .
\]
Indeed, let $b_T=2rL^2/\kappa^2$. For functions vanishing at the wall, we have in $r\,dr$
\[
 (-b_T\partial_r)^*=b_T\partial_r+\frac{(rb_T)'}r,
 \qquad \frac{(rb_T)'}r
 =\frac{4L^2}{\kappa^2}-\frac{4r^2L^4}{\kappa^4}
 =\frac{4N^2L^2}{\kappa^4}.
\]
Therefore, $T+T^*-2\Delta_{n,l}$ is the multiplication by the last coefficient.
By \eqref{engwk:moments} and $p\le A$, we get
$\|G_1\|\lesssim\nu N^2L^2p^{-4}A^{-1/2}$.

\emph{Step 2. The bound for $\phi_0$.} We prove that
\begin{equation}\label{engwk:ellmoment}
 \|\phi_0/\kappa^2\|\lesssim p^{-5/2}A^{-2},
\end{equation}
which gives the bound for $G_2$. For $\|g\|=1$, let $\theta=T_D^{-1}g$. By the coercivity in the proof of Lemma~\ref{rw11:disk}, we have
$\|(\theta',k\theta)\|\lesssim p^{-1}$ and $\|\theta\|\lesssim p^{-2}$.
On $r>1/2$, the equation gives $\|\theta''\|\lesssim1$, since $k^2\lesssim p^2$.
By the one-dimensional Sobolev inequality on this interval,
$\|\theta'\|_\infty\lesssim p^{-1/2}$, and therefore
$|\theta(r)|\lesssim(1-r)p^{-1/2}$ there.
By the self-adjointness in $r\,dr/\kappa^2$, we have
\[
(\phi_0/\kappa^2,g)=(u,\theta/\kappa^2) .
\]
The part on $r>1/2$ is bounded by
$Cp^{-5/2}\int_{1/2}^1(1-r)|u(r)|\,dr\lesssim p^{-5/2}A^{-2}$,
summing the exponential bound for the mass over intervals of length $A^{-1}$, and
the part on $r<1/2$ is $O(N^{-2}p^{-2}A^{-1/2}e^{-c_1 A})$.
By duality, we obtain \eqref{engwk:ellmoment}.
\end{proof}

\begin{proof}[Proof of Theorem~\ref{rw11:wall}]
\emph{Step 1. The error.} Applying Proposition~\ref{rw11:forced} to the sources of Lemma~\ref{rw11:residual} and adding the result to $(u,u,\phi_0)$,
we obtain the existence and uniqueness of the normalized solution.
Let $\phi_e=\phi-\phi_0$ and $W_e=W-u$. As in the proof of Lemma~\ref{rw11:residual}, we have
$\|\phi_e''\|_{r>1/2}+\|\phi_e'\|_{r>1/2}\lesssim\|W_e\|$. For $g=\phi_e'$ on $I=(1/2,1)$, integrating $(|g|^2)'$ from an
interior point to the wall and averaging over this point, we get
\[
 |g(1)|^2\le 2\|g\|_{2,I}^2+2\|g\|_{2,I}\|g'\|_{2,I}
 \lesssim \|\phi_e'\|\,\|W_e\|.
\]
Let $F_e=\|(G_1,G_2)\|$. By the two terms in \eqref{engwk:forced}, we have
\[
 \|W_e\|\le C F_e/B,\qquad
 \|\phi_e'\|\le \frac{C p^{5/2}F_e}{N^2L^{1/2}B^{1/2}},
 \qquad
 |\phi_e'(1)|\le\frac{C p^{5/4}F_e}{N L^{1/4}B^{3/4}} .
\]
Let $Q=(\tau N)^{3/8}+(\tau |\lambda|)^{1/4}\asymp (B/L)^{3/4}$.
By Lemma~\ref{rw11:residual}, we get
\[
 A|\phi_e'(1)|\lesssim
 \frac{\tau L^2 N A^{1/2}}{p^{11/4}Q}
 +\frac{N}{p^{5/4} A Q}.
\]

\emph{Step 2. Conclusion.} For $|\lambda-1|<1/2$, we have $A Q\gtrsim\tau^{-1/3}\tau^{1/4}$, and otherwise $A Q\gtrsim\tau^{-1/2}\tau^{3/8}$.
Therefore, the second term is $O(\tau^{1/12})$. For the first term, we use
$A^{1/2}\lesssim p^{1/2}+\tau^{-1/4}+\tau^{-1/4}|\lambda|^{1/4}$. The
resulting three terms are bounded by
\[
 C\big(\tau^{5/8}L^2N^{5/8}p^{-9/4}
       +\tau^{3/8}L^2 N^{5/8}p^{-11/4}
       +\tau^{1/2}L^2 Np^{-11/4}\big)
 \lesssim \tau^{1/4}\nu^{3/8}+\tau^{3/8}+\tau^{1/4}\nu^{1/4}.
\]
Here we used $L^2N^{5/8}p^{-9/4}\le L^{3/8}$, $L^2N^{5/8}p^{-11/4}\le1$ and $L^2Np^{-11/4}\le L^{1/4}$. Since $\tau L=\nu$ and $\tau\le\nu/\ell_0$, we get $A|\phi_e'(1)|=o(1)$ uniformly.
Let $c_0$ be the constant in Lemma~\ref{rw11:scalar}.
We choose $\nu_0$ such that $A|\phi_e'(1)|\le c_0/2$. By the triangle inequality,
\[
 |\phi'(1)|\ge|\phi_0'(1)|-|\phi_e'(1)|\ge c_0/(2A).
\]
\end{proof}

\subsection{An ordinary inverse with three zero wall values}
\label{engwf:sec}
We first prove Proposition~\ref{rw11:forced} for real spectral parameters. The term with $l\Im\lambda$ is then bounded by means of the mass term.
We take $U$ and $W$ as independent unknowns and recover $\phi$ from $T\phi=W$. The wall conditions are $U(1)=W(1)=\phi(1)=0$, while $\phi'(1)$ is free.
By conjugation, we assume $l=L$. Let $\xi=\lambda$ be real. We denote
$F=\|(G_1,G_2)\|$, $M=\|(U,W)\|$, $Z=FM$, $d_u=\|(U',kU)\|$,
$d_w=\|(W',kW)\|$, $d_*=d_u+d_w$ and
\[
 E^2=\|\phi'/\kappa\|^2+\|\phi/r\|^2,\qquad
 C_0(r)=4N^2L^2/\kappa^4,\qquad S=2\Delta_{n,l}-T,\qquad T^*=S+C_0.
\]

\begin{lemma}[Energy identities for the independent fields]\label{rw11:energy}
For real $\xi$, the solution of the auxiliary problem satisfies
\begin{equation}\label{engwf:energy}
 2\nu d_u^2\le Z,\qquad
 \left|L\int(\xi-r^2)(|U|^2+|W|^2)r\,dr-4LN^2E^2\right|
 \le Z+C\nu d_u d_w .
\end{equation}
It also satisfies
\begin{align}
 \nu d_w^2&\lesssim Z+\nu d_ud_w+
 L\int |\xi-r^2|\,|U W|r\,dr,\label{engwf:cross1}\\
 \nu d_w^2&\lesssim Z+\nu(d_u^2+d_ud_w)+L E\|rU\|.
 \label{engwf:cross2}
\end{align}
\end{lemma}
\begin{proof}
\emph{Step 1. Proof of \eqref{engwf:energy}.} Let $(f,g)=\int_0^1 f\bar g\,r\,dr$. By the bound for the drift term in the proof of Lemma~\ref{rw11:disk}, the real parts of the forms of $-T$ and $-S$ are at least
$c\|(v',kv)\|^2$.
With $\mathcal C=(TU,W)$, we have
$(T^*W,U)-(TU,W)=\overline{\mathcal C}-\mathcal C$.
Integrating by parts in the symmetric measure, we also have
\[
 (\phi/\kappa^2,W)
 =\int_0^1\phi\overline{T\phi}\,\frac{r\,dr}{\kappa^2}
 =-\int_0^1\left(\frac{|\phi'|^2}{\kappa^2}
                   +\frac{|\phi|^2}{r^2}\right)r\,dr=-E^2 .
\]
Taking the inner products of the two equations with $U$ and $W$ and adding them, we obtain
\begin{align*}
 (G_1,U)+(G_2,W)
 &=2\nu d_u^2-2i\nu\Im\mathcal C\\
 &\quad+iL\!\int_0^1 (\xi-r^2)(|U|^2+|W|^2)r\,dr-4iLN^2E^2 .
\end{align*}
Taking the real and imaginary parts and using $|\mathcal C|\lesssim d_ud_w$, we get \eqref{engwf:energy}.

\emph{Step 2. The cross estimates.} Taking the inner product of the first equation with $W$, we have
\[
 -\nu\Re(T^*W,W)=-\Re(G_1,W)-2\nu\Re(\Delta_{n,l} U,W)
                    +\Re(iL(\xi-r^2)U,W).
\]
This gives \eqref{engwf:cross1}. For \eqref{engwf:cross2}, we add the inner product of the second equation with $U$.
The two potential terms have zero real part, since
$(\xi-r^2)U\overline W+(\xi-r^2)W\overline U$ is real. Therefore,
\begin{align*}
 -\nu\Re(T^*W,W)
 &=-\Re\big((G_1,W)+(G_2,U)\big)
 -2\nu\Re(\Delta_{n,l} U,W)-\nu\Re(TU,U)\\
 &\qquad +4L\Re(in^2\phi/\kappa^2,U).
\end{align*}
Here $N^2/\kappa^2\le1$ and
$|(N^2\phi/\kappa^2,U)|\le E\|rU\|$. Integrating by parts, we bound the remaining diffusion terms
by $C d_ud_w$ or $C d_u^2$, and \eqref{engwf:cross2} follows.
\end{proof}

Let $B_0=\sqrt{\nu NL}+(\nu|\xi|L^2)^{1/3}$.
\begin{lemma}[Exterior real spectrum]\label{rw11:exterior}
If $\xi\le0$ or $\xi\ge1$, then
\[
 B_0 M\le CF,\qquad \nu d_*^2+LN^2E^2\le CFM .
\]
\end{lemma}
\begin{proof}
\emph{Step 1. The case $\xi\le0$.} By \eqref{engwf:energy}, we have
\[
L\big(\|\sqrt{r^2-\xi}(U,W)\|^2+N^2 E^2\big)\lesssim Z+\nu d_ud_w .
\]
Inserting this in \eqref{engwf:cross1} and using $2\nu d_u^2\le Z$,
we get $\nu d_*^2\lesssim Z$, and therefore the right-hand side is $O(Z)$.
By $M^2\le N^{-1}d_*\|r(U,W)\|$, we obtain
$(N\sqrt{\nu L}+L|\xi|)M\lesssim F$, where, by Young's inequality, this coefficient is at least
$cB_0$. Moreover, we have $\|\phi'\|\le p E\lesssim p (N\sqrt L)^{-1}\sqrt{Z}$.

\emph{Step 2. The case $\xi\ge1$: the curvature term.} Let $b=\xi-r^2$, $H=br^N$ and $dm=r\,dr/\kappa^2$.
By the product rule, $b'=-2r$ and $Tb=-4N^2/\kappa^2-k^2b$, we have
\[
 -\frac{TH}{H}=L^2+\frac{2NL^2}{\kappa^2}
                   +\frac{4N+4N^2/\kappa^2}{b}.
\]
For a compactly supported $v$, substituting $v=H(v/H)$ in the elliptic form
and integrating the cross term by parts, we obtain
\[
 \int (|v'|^2+k^2|v|^2)\,dm
 =\int H^2|(v/H)'|^2\,dm+\int\frac{-TH}{H}|v|^2\,dm .
\]
Since $\kappa^2\ge N^2$, the last coefficient is at least
$4N^2(N+1)/(b\kappa^2)$. By density and Fatou's lemma, this bound also holds
for $v=\phi$, including the case $\xi=1$. Therefore,
\begin{align*}
 E^2&\ge4N^2(N+1)\|\phi/(\kappa^2\sqrt b)\|^2,\\
 E^2=-\Re\!\int W\bar\phi\,dm
 &\le\|\sqrt b W\|\,\|\phi/(\kappa^2\sqrt b)\|
 \le\frac{\|\sqrt b W\|E}{2N\sqrt{N+1}} .
\end{align*}
Thus, $4N^2E^2\le(N+1)^{-1}\|\sqrt b W\|^2$ in
\eqref{engwf:energy}. Using the remaining positive terms in
\eqref{engwf:cross1}, we obtain
\[
\nu d_*^2+L\|\sqrt b(U,W)\|^2+LN^2E^2\lesssim Z .
\]

\emph{Step 3. The case $\xi\ge1$: the bound for $M$.} Let $g=(U,W)$ and $a=(\nu/L)^{1/3}<1/4$. Integrating $g'$
from the wall and using $1-r^2\ge a$ on $r\le1-a$, we get
\[
 M^2\lesssim a^2d_*^2+a^{-1}\|\sqrt{1-r^2}\,g\|^2.
\]
By $La^3=\nu$ and $k\ge p$, we obtain
$(\nu p^2+La+L(\xi-1))M\lesssim F$. This coefficient is at least $cB_0$, since
$\sqrt{(\nu/L)N}\lesssim (\nu/L)N^2+a$ and
$(\nu\xi/L)^{1/3}\lesssim a+(\xi-1)$ for $\xi\ge1$.
The bound for $\|\phi'\|$ follows from $\|\phi'\|\le pE$, as in Step~1.
\end{proof}
For $0<\xi<1$, let $R=\sqrt\xi$, $t=\nu/(LR^4)$, $h=t^{1/3}$,
$J=LR$ and $K=(N^2+J^2)^{1/2}$.

\begin{lemma}[Interior frequencies controlled by diffusion]\label{rw11:diffusion}
Let $0<c<1/4$ be fixed. If $h\ge c$, $Nh\ge1$ or $Jh\ge c$, then
\[
 B_0 M+N^2L^{1/2}B_0^{1/2}p^{-5/2}\|\phi'\|\le C_cF .
\]
\end{lemma}
\begin{proof}
\emph{Step 1. The case $h\ge c$ or $Nh\ge1$.} In this case, $\xi^2 L\lesssim_c \nu N^3$.
Let $X_r=\|rU\|$ and $Y_r=\|r(U,W)\|$. By \eqref{engwf:energy}
and $M^2\le N^{-1}d_*Y_r$, we have
\[
 L(Y_r^2+N^2 E^2)\lesssim Z+\nu N d_*^2 .
\]
Inserting this bound for $E$ in \eqref{engwf:cross2} and using Young's inequality, we get
$\nu d_*^2\lesssim Z+(L/N)X_r^2$.
Taking the imaginary part of the inner product of the first equation with $U$, we have
\begin{align*}
LX_r^2&\le Z+C\nu d_ud_w+L\xi N^{-1} X_r d_u\\
&\le Z+C\nu d_ud_w+C_c\nu N d_u^2+LX_r^2/2 .
\end{align*}
Combining the two inequalities and using $\nu d_u^2\lesssim Z$,
we obtain $\nu d_*^2\lesssim Z$ and $L(Y_r^2+N^2E^2)\lesssim N Z$.
By $M^2\le N^{-1}d_*Y_r$, we get $\sqrt{\nu NL}\,M\lesssim F$, where
$B_0\lesssim_c\sqrt{\nu NL}$. The bound for $\phi'$ follows from
$\|\phi'\|\le p E$ and $p/\sqrt N\le p^{5/2}/N^2$.

\emph{Step 2. The case $h<c$, $Nh<1$ and $Jh\ge c$.} In this case, $J>1$ and
$\nu L^3=(Jh)^3J\ge c^3$.
Let $U_{\mathrm d}=U-W$. Subtracting the equations, we obtain
\[
 (-\nu T^*+iL(\xi-r^2))U_{\mathrm d}=G_1-G_2-\nu C_0 U+4iN^2L\phi/\kappa^2 .
\]
We take the real part of the inner product with $U_{\mathrm d}$, where the curvature term can be paired with $U$, since $(\phi/\kappa^2,W)$ is real.
We have $C_0\le C Lk$, and by coercivity,
$\|\phi\|\lesssim L^{-2}M$. Therefore, with $d_{\mathrm d}=\|(U_{\mathrm d}',kU_{\mathrm d})\|$, we get
\[
 \nu d_{\mathrm d}^2\lesssim Z+\nu d_u d_{\mathrm d}+C L^{-2}M d_u
 \lesssim_c Z+\nu d_u(d_{\mathrm d}+d_u),
\]
where we used $M\le C L^{-1}(d_{\mathrm d}+d_u)$ and $L^{-3}\lesssim_c\nu$.
Therefore, $\nu d_*^2\lesssim_c Z$ and $\nu L^2 M\lesssim_c F$, where
$B_0\lesssim_c \nu L^2$ by $Nh<1$ and $Jh\ge c$.
Indeed, the two contributions to $B_0$ satisfy
\[
 \frac{\sqrt{\nu NL}}{\nu L^2}=\frac{\sqrt{Nh}}{(Jh)^2},
 \qquad
 \frac{(\nu \xi L^2)^{1/3}}{\nu L^2}=\frac1{(Jh)^2}.
\]
By the elliptic bound and $L^{-3}\lesssim_c\nu$, we also have
$\|4N^2L\phi/\kappa^2\|\lesssim L^{-1}M\lesssim_c F$.
Since $\kappa\le p$, we have $\|\phi\|\lesssim p^2(N^2L)^{-1}F$.
Coercivity now gives
\[
 \|\phi'\|^2\lesssim-\Re(W,\phi)\le M\|\phi\|
 \lesssim_c \frac{p^2 F^2}{N^2LB_0}.
\]
This proves the claim since $N p^{-3/2}\le1$.
\end{proof}

It remains to consider $h<c$, $Nh<1$ and $Jh<c$.
Let $\ScaledRadius=r/R$, $b_*=1/R$,
$\CriticalCoordinate=1-\ScaledRadius^2$, $\kappa_{\ScaledRadius}^2=N^2+J^2\ScaledRadius^2$, $k_{\ScaledRadius}=\kappa_{\ScaledRadius}/\ScaledRadius$,
$\alpha=N^2/\kappa_{\ScaledRadius}^2$ and $D_{k,\ScaledRadius}=(\partial_{\ScaledRadius},k_{\ScaledRadius})$.
We use $\Delta_{n,J}$ in $\ScaledRadius$ and rescale $T$, $S$ and $C_0$ accordingly.
We rescale $\phi$ to $v(\ScaledRadius)=\phi(R\ScaledRadius)/R^2$, $(W,U)$ to $(w,u)$, and the data
to $f_j(\ScaledRadius)=G_j(R\ScaledRadius)/(LR^2)$. All local norms and the real forms for $T$ and $S$ use the measure $\ScaledRadius\,d\ScaledRadius$.
Let $f=\|(f_1,f_2)\|$, $m=\|(w,u)\|$, $d_v=\|D_{k,\ScaledRadius}(w,u)\|$ and
$e=\|D_{k,\ScaledRadius}v\|$. Dividing \eqref{engwk:sys} by $LR^2$ gives
\begin{align*}
 -t(2\Delta_{n,J}u-T^*w)+i\CriticalCoordinate u&=f_1,\\
 -tTu+i\CriticalCoordinate w+4i\alpha v&=f_2,\qquad Tv=w .
\end{align*}
The three wall values vanish at $b_*$.
\begin{lemma}[Two-field estimate with curvature treated as a source]\label{rw11:pre}
For a sufficiently small absolute $c$, the rescaled solution satisfies
\begin{equation}\label{engwf:pre}
 \sqrt h\,m+\sqrt t\,d_v\lesssim h^{-1/2}f+K^{-1/2}e .
\end{equation}
\end{lemma}
\begin{proof}
\emph{Step 1. The scalar inverse.} For $P_K=i\CriticalCoordinate-tK_1$
with $K_1=T$ or $S$ and zero Dirichlet value at $b_*$, let $P_Kz$ be the sum of an $L^2$ source of norm $f_o$ and a source of dual norm $f_d$, where the duality is with respect
to $\|D_{k,\ScaledRadius} g\|$. Then
\[
 h\|z\|+h^2\|D_{k,\ScaledRadius} z\|\lesssim f_o+h^{-1}f_d,\qquad P_Kz=\text{source}.
\]
Indeed, $t\|D_{k,\ScaledRadius}z\|^2\lesssim f_o\|z\|+f_d\|D_{k,\ScaledRadius}z\|$.
We take the imaginary part of the inner product with $z$ times a smooth function which equals the sign of $\CriticalCoordinate$ for
$|\ScaledRadius-1|>h$. The dual pairing with this function is bounded by its $D_{k,\ScaledRadius}$ norm, which is at most
$C(\|D_{k,\ScaledRadius}z\|+h^{-1}\|z\|)$. Therefore, $h$ times the squared mass outside
$|\ScaledRadius-1|<2h$ is bounded by
$C(f_o\|z\|+(f_d+t\|D_{k,\ScaledRadius}z\|)(\|D_{k,\ScaledRadius}z\|+h^{-1}\|z\|))$.
The squared mass inside is at most $C h\|z\|(\|z\|+\|D_{k,\ScaledRadius}z\|)$ by the
one-dimensional trace inequality on a fixed annulus, where $z$ is extended by zero beyond
the wall. With $X=\|z\|$, $Y=\|D_{k,\ScaledRadius}z\|$ and $t=h^3$,
the mixed terms satisfy
\[
 (h^2Y+h^{-1}f_d)X
 \le \varepsilon hX^2+C_\varepsilon(tY^2+t^{-1}f_d^2).
\]
Absorbing $O(h^2 X^2)$ for small $h$ and using the real part, we get
\[
 hX^2\lesssim f_oX+tY^2+t^{-1}f_d^2,\qquad
 tY^2\lesssim f_oX+t^{-1}f_d^2 .
\]
These inequalities give the claim.
All drift coefficients are $O(k_{\ScaledRadius})$, so that these estimates hold
uniformly on the expanding intervals. For fixed parameters, the Dirichlet
resolvent is compact and the kernel is trivial, so that the scalar equation is solvable.

\emph{Step 2. The system without curvature.} Subtracting the two equations and using
$S$ for the diffusion of the difference, we obtain
\[
 (i\CriticalCoordinate-tS)(u-w)=f_1-f_2-tC_0w,\qquad
 (i\CriticalCoordinate-tT)w=f_2+tT(u-w).
\]
In the second equation, the additional source has dual norm at most $Ct\|D_{k,\ScaledRadius}(u-w)\|$.
In the first equation, $t\|C_0\|_\infty/h\le4(hJ)^2/N^2$, and this term is bounded by means of the left-hand side for $c$ sufficiently
small. Therefore, for $L^2$ and dual
sources in either equation, the system without curvature satisfies
$h m+h^2d_v\lesssim f_o+h^{-1}f_d$.

\emph{Step 3. The curvature term.} Let $-4i\alpha v$ be the only source in the second equation, and let the first equation be homogeneous. We prove that $\sqrt h\,m+\sqrt t\,d_v\lesssim K^{-1/2}e$.
Let $w_a=-4\eta_h\alpha v/\CriticalCoordinate$ and $u_a=0$, where
$\eta_h=\eta(\CriticalCoordinate/h)$ for a fixed even smooth cutoff $0\le\eta\le1$,
zero on $[-1,1]$ and one outside $[-2,2]$. This pair satisfies the homogeneous wall conditions and is regular at the axis. On a fixed critical annulus, we have $|v|\le C K^{-1/2}e$
by interpolation, where $v$ is extended by zero beyond a finite wall. Outside this annulus,
$|\CriticalCoordinate|\gtrsim1+\ScaledRadius^2$, $k_{\ScaledRadius}\ge N/\ScaledRadius$ and $|\alpha'|\lesssim k_{\ScaledRadius}$. Differentiating $w_a$, we get
\[
 \|w_a\|\lesssim(hK)^{-1/2}e,\qquad
 \|D_{k,\ScaledRadius}w_a\|\lesssim h^{-3/2}K^{-1/2}e,
\]
where the term with the derivative of $v$ is bounded by $Ch^{-1}e\le Ch^{-3/2}K^{-1/2}e$, since $hK\lesssim1$. After subtracting $(w_a,u_a)$, the remaining $L^2$ source has norm at most $C\sqrt{h/K}\,e$, and the diffusion of $w_a$ in the first equation
is a dual source of size $Ct\|D_{k,\ScaledRadius}w_a\|$. By Step~2, we get $\sqrt h\,m+\sqrt t\,d_v\lesssim K^{-1/2}e$. For the source $(f_1,f_2)$, Step~2 gives $h m+h^2d_v\lesssim f$. Adding the two inequalities and using $t=h^3$, we obtain \eqref{engwf:pre}.
\end{proof}

\begin{lemma}[Large critical frequency]\label{rw11:large}
There exists an absolute constant $K_*\ge1$ such that, for $K\ge K_*$,
\begin{equation}\label{engwf:core}
  h m+\sqrt{th}\,d_v+\sqrt h\,e\le C f .
\end{equation}
\end{lemma}
\begin{proof}
\emph{Step 1. The elliptic form.} We have $ce^2\le-\Re(w,v)$ in the measure $\ScaledRadius\,d\ScaledRadius$. The inner product of
$(1-\eta_h)w$ with $v$ is at most $C\sqrt{h/K}\,m e$.
In the remaining part, by the second equation, we have
\[
 w=\frac{f_2+tTu}{i\CriticalCoordinate}-\frac{4\alpha v}{\CriticalCoordinate}.
\]
On the critical annulus, as in Step~3 of the proof of Lemma~\ref{rw11:pre},
$\|\eta_h v/\CriticalCoordinate\|\lesssim(hK)^{-1/2}e$ and
$\|D_{k,\ScaledRadius}(\eta_h v/\CriticalCoordinate)\|\lesssim h^{-3/2}K^{-1/2}e$. Outside this annulus, these bounds follow from $k_{\ScaledRadius}(1+\ScaledRadius^2)\gtrsim K$,
$|\CriticalCoordinate'|/\CriticalCoordinate^2\lesssim k_{\ScaledRadius}$ and $|\CriticalCoordinate|\gtrsim1+\ScaledRadius^2$.

\emph{Step 2. The curvature term.} In the upper bound for $-\Re(w,v)$, the curvature term is
$4\int\eta_h\alpha|v|^2 \ScaledRadius\,d\ScaledRadius/\CriticalCoordinate$. Outside a fixed critical annulus, its
part on $\ScaledRadius>1$ is nonpositive, and on $\ScaledRadius<1$, we use
$\CriticalCoordinate\gtrsim1$ and $\alpha/k_{\ScaledRadius}^2\lesssim K^{-2}$. For the integral over the annulus, we
choose a smooth cutoff $\chi$ even in $\CriticalCoordinate$ and take $\eta_h$ also even in $\CriticalCoordinate$.
We extend $v$ by zero beyond $b_*$ and substitute
$\ScaledRadius\,d\ScaledRadius=-d\CriticalCoordinate/2$. Since
$v(b_*)=0$, the extension is in $H^1$, and we have
\[
 \|v\|_\infty\lesssim\|v\|_2^{1/2}\|v\|_{H^1}^{1/2}
      \lesssim K^{-1/2}e,\qquad
 |v(\CriticalCoordinate)-v(0)|\lesssim\sqrt{|\CriticalCoordinate|}\,e .
\]
The coefficient $\alpha=N^2/(N^2+J^2(1-\CriticalCoordinate))$ has a bounded derivative on
this annulus. Therefore, for $P(\CriticalCoordinate)=\alpha|v|^2$, we have
\[
 |P(\CriticalCoordinate)-P(0)|\lesssim
 e^2\big(K^{-1/2}\sqrt{|\CriticalCoordinate|}+K^{-1}|\CriticalCoordinate|\big) .
\]
Since $\chi\eta_h$ is even, we get
\begin{align*}
 \int_{-1/K}^{1/K}\frac{\chi\eta_h P}{\CriticalCoordinate}\,d\CriticalCoordinate
 &=\int_{-1/K}^{1/K}\frac{\chi\eta_h(P-P(0))}{\CriticalCoordinate}\,d\CriticalCoordinate,\\
 \left|\int_{-1/K}^{1/K}\frac{\chi\eta_h P}{\CriticalCoordinate}\,d\CriticalCoordinate\right|
 &\lesssim e^2\int_0^{1/K}\big(K^{-1/2}y^{-1/2}+K^{-1}\big)\,dy
 \lesssim K^{-1}e^2 .
\end{align*}
This also holds if the
wall cuts the annulus, since the zero extension and the estimate for
$P-P(0)$ hold on the full symmetric interval. On the complement of this interval, the
integral is bounded by $C K\|v\|_{2,\mathrm{annulus}}^2\lesssim K^{-1}e^2$.
Therefore, we obtain
\[
 e\lesssim K^{-1/2}(\sqrt h\,m+h^{-1/2}f+\sqrt t\|D_{k,\ScaledRadius}u\|)
             +K^{-1}e.
\]
By \eqref{engwf:pre}, the right-hand side is bounded by
$C(hK)^{-1/2}f+C K^{-1}e$. Taking $K_*\ge2C$, we get $\sqrt h\,e\lesssim f$, and by \eqref{engwf:pre} again, we obtain \eqref{engwf:core}.
\end{proof}

\begin{lemma}[Vanishing of a finite-energy critical profile]\label{wd:limitcritical}
Let $N\ge1$, $J_*\ge0$, $1\le b_\infty\le\infty$,
$\kappa_*^2=N^2+J_*^2\ScaledRadius^2$, $k_*=\kappa_*/\ScaledRadius$, $\alpha_*=N^2/\kappa_*^2$.
Let $T_*$ be the corresponding radial operator and $\CriticalCoordinate=1-\ScaledRadius^2$.
Suppose that $v_*$ satisfies
\[
 \CriticalCoordinate T_*v_*+4\alpha_*v_*=0\quad\text{on }(0,b_\infty)\setminus\{1\},
 \qquad \int_0^{b_\infty}(|v_*'|^2+k_*^2|v_*|^2)\ScaledRadius\,d\ScaledRadius<\infty.
\]
If $v_*(1)=0$ and $v_*(b_\infty)=0$ whenever $b_\infty<\infty$,
then $v_*=0$.
\end{lemma}
\begin{proof}
Let $m_*=\ScaledRadius/\kappa_*^2$ and $z=v_*/\CriticalCoordinate$. We have
\begin{align*}
 m_*^{-1}(m_*\CriticalCoordinate')'&=-4N^2/\kappa_*^2=-4\alpha_* ,\\
 (m_*\CriticalCoordinate^2z')'&=\{m_*(\CriticalCoordinate v_*'-v_*\CriticalCoordinate')\}'
   =m_*\{\CriticalCoordinate T_*v_*-v_*T_*\CriticalCoordinate\}
   =m_*k_*^2\CriticalCoordinate^2 z .
\end{align*}
Near $\ScaledRadius=1$, by $v_*(1)=0$ and Hardy's inequality, $z=v_*/\CriticalCoordinate\in L^2$, and by the equation, $v_*\in H^2$ on each side up to the circle. Therefore,
\[
 z=O(1),\qquad \CriticalCoordinate^2z'=\CriticalCoordinate v_*'-\CriticalCoordinate'v_*\longrightarrow0\qquad(\ScaledRadius\to1^\pm).
\]
We multiply the equation for $z$ by $\bar z$ and integrate separately on both sides of the circle. The endpoint terms vanish by the limit above and by the Dirichlet condition at a finite wall.
For a cutoff $\chi$ near zero or infinity, we have
$|\chi'|\lesssim \ScaledRadius^{-1}$ and $m_*\le \ScaledRadius/N^2$. Taking the inner product with $\chi^2 z$
and the real part, we get
\begin{align*}
 \int m_*\CriticalCoordinate^2\chi^2(|z'|^2+k_*^2|z|^2)\,d\ScaledRadius
   &=-2\Re\int m_*\CriticalCoordinate^2\chi\chi' z'\bar z\,d\ScaledRadius,\\
 \int m_*\CriticalCoordinate^2\chi^2(\tfrac12|z'|^2+k_*^2|z|^2)\,d\ScaledRadius
   &\le2\int m_*|\chi'|^2 |v_*|^2\,d\ScaledRadius
   \lesssim\int_{\operatorname{supp}\chi'} |v_*|^2\,\frac{d\ScaledRadius}{\ScaledRadius}.
\end{align*}
Since the energy is finite, the last term tends to zero. Therefore,
\[
 \int m_*\CriticalCoordinate^2\bigl(|z'|^2+k_*^2|z|^2\bigr)\,d\ScaledRadius=0,\qquad v_*=0.
\]

\end{proof}

\begin{lemma}[Bounded critical frequency]\label{rw11:bounded}
For the $K_*$ of Lemma~\ref{rw11:large}, there exists $c_*>0$ such that
\eqref{engwf:core} holds for $1\le K\le K_*$, $h<c_*$, $Nh<1$ and $Jh<c_*$.
The constant is uniform as $b_*\downarrow1$ and as $b_*\to\infty$.
\end{lemma}
\begin{proof}
\emph{Step 1. The sequence.} It suffices to prove the estimate for some sufficiently small $c$.
Otherwise, there are sequences with $h_j\to0$, $K_j\le K_*$, $e_j=1$ and
$f_j/\sqrt{h_j}\to0$, since \eqref{engwf:pre} controls the
other terms by $e$ and $f$. Passing to a subsequence, we assume that $N$ is
fixed and that $J$ and $1/b_*$ converge. The functions $v_j$, extended by zero beyond a finite wall, converge uniformly
on every fixed closed annulus
and weakly in the energy norm on compact subintervals of the limiting domain.
The limit $v_*$ has finite energy and zero trace at a finite limiting
wall. By \eqref{engwf:pre}, $\sqrt h\,m=O(1)$, and by the real part of the energy
identity, $2t\|D_{k,\ScaledRadius}u\|^2\le f m$, so that $\sqrt t\|D_{k,\ScaledRadius}u\|=o(1)$.

\emph{Step 2. The critical trace.} We prove that $v_*(1)=0$. If the wall tends to $1$, this follows
from the wall value and the uniform H\"older bound with exponent $1/2$. Otherwise, we take the inner product of the
second equation with a smooth bump centered at $\ScaledRadius=1$ with integral one in $\ScaledRadius\,d\ScaledRadius$ and
width $a h$, where $0<a<1$ is fixed. We denote this function by $\varphi_{ah}$ and let $d\mu=\ScaledRadius\,d\ScaledRadius$.
Since $|\CriticalCoordinate|\lesssim ah$ on its support, we have
\begin{align*}
 \|\CriticalCoordinate\varphi_{ah}\|_{L^2(d\mu)}&\lesssim(ah)^{1/2},
 &\|D_{k,\ScaledRadius}\varphi_{ah}\|_{L^2(d\mu)}&\lesssim(ah)^{-3/2},\\
 4\left|\int \alpha v\varphi_{ah}\,d\mu\right|
 &\le C\left((ah)^{1/2}m+
       t(ah)^{-3/2}\|D_{k,\ScaledRadius}u\|+f(ah)^{-1/2}\right)\\
 &\le C\sqrt a+o_j(1)(a^{-3/2}+a^{-1/2}).
\end{align*}
Here we used $t=h^3$, $\sqrt h\,m\lesssim1$ and
$\sqrt t\,\|D_{k,\ScaledRadius}u\|+f/\sqrt h\to0$. By the local uniform convergence,
we get $4|\alpha_*(1)v_*(1)|\le C\sqrt a$. Letting $a\to0$ and using $\alpha_*(1)>0$, we obtain
$v_*(1)=0$.

Away from $\ScaledRadius=1$, by $Tv=w$, the second equation and the bound for the viscous term, the limit satisfies
$\CriticalCoordinate T_*v_*+4\alpha_*v_*=0$ in the sense of distributions.
By Lemma~\ref{wd:limitcritical} on
the limiting domain, $v_*=0$.

\emph{Step 3. The energy.} Fix $0<a<1$ and set $\ell=ah$,
$\psi=\eta_\ell v/\CriticalCoordinate$, omitting the index $j$.
The second equation gives
\begin{align*}
 c e^2\le-\Re(w,v)
 &=-\Re((1-\eta_\ell)w,v)
   -\Re\big((f_2+tTu)/i,\psi\big)\\
 &\quad+4\int \frac{\eta_\ell\alpha |v|^2}{\CriticalCoordinate}\,d\mu .
\end{align*}
Here $\psi$ has zero wall trace even when $b_*-1<\ell$.
The bounds for $\psi$ in Step~1 of the proof of Lemma~\ref{rw11:large}
use only $K\ge1$ and $\ell K\lesssim1$, with $\ell$ in place of $h$.
Since $e=1$, we have
\begin{align*}
 |((1-\eta_\ell)w,v)|&\lesssim\sqrt{\ell}\,m\lesssim\sqrt a,\\
 |(f_2+tTu,\psi)|
 &\lesssim f\ell^{-1/2}+t\ell^{-3/2}\|D_{k,\ScaledRadius}u\|\\
 &=a^{-1/2}f/\sqrt h+a^{-3/2}\sqrt t\,\|D_{k,\ScaledRadius}u\|
 \longrightarrow0 .
\end{align*}
Thus the bound is uniform in the position of the wall. In the curvature term, the part on $\ScaledRadius>2$ is nonpositive, and
\[
 \int_0^{\varepsilon}|v_j|^2\ScaledRadius\,d\ScaledRadius
 \le \varepsilon^2\int_0^{\varepsilon}|v_j|^2\,d\ScaledRadius/\ScaledRadius
 \le C\varepsilon^2 .
\]
Away from $|\CriticalCoordinate|<\varepsilon$ on the remaining annulus, $v_j\to0$ uniformly. On the symmetric interval $|\CriticalCoordinate|<\varepsilon$, we extend $v_j$ by zero beyond a finite wall. As in Step~2 of the proof of Lemma~\ref{rw11:large}, the constant part of $\alpha |v_j|^2$ cancels, and the remainder is bounded by $C\int_0^{\varepsilon} y^{-1/2}\,dy$. Therefore,
\[
 c\le \limsup_{j\to\infty}(-\Re(w_j,v_j))
     \le C(\sqrt a+\varepsilon^2+\sqrt\varepsilon).
\]
Letting $a,\varepsilon\to0$, we get a contradiction with $e_j=1$. This proves~\eqref{engwf:core}, also when the wall tends to the critical circle.
\end{proof}

\begin{proof}[Proof of Proposition~\ref{rw11:forced}]
\emph{Step 1. Real $\lambda$.} First fix the small constant in
Lemma~\ref{rw11:pre}, then $K_*$ in Lemma~\ref{rw11:large}
and $c_*$ in Lemma~\ref{rw11:bounded}. Use a single $c$ smaller than
both small constants and $1/4$ in Lemma~\ref{rw11:diffusion}.
By Lemmas~\ref{rw11:exterior} and~\ref{rw11:diffusion}, the estimate holds for the exterior
intervals and in the three diffusion regimes. In the remaining region,
Lemmas~\ref{rw11:large} and~\ref{rw11:bounded} give \eqref{engwf:core}.
We return to $r=R\ScaledRadius$. Since $Nh\le1$, we have
$B_0=LR^2h(1+\sqrt{Nh})\asymp LR^2h$, and therefore
\begin{align*}
 F&=LR^3 f, & M&=Rm, & \|\phi'\|&\le R^2e,\\
 B_0 M&\lesssim LR^3h m\lesssim F,
 &\sqrt{LB_0}\,\|\phi'\|&\lesssim LR^3\sqrt h\,e\lesssim F .
\end{align*}
Since $N^2p^{-5/2}\le1$, these are the two bounds in \eqref{engwk:forced}
with $B=B_0$.

\emph{Step 2. Complex $\lambda$.} We move $-L\Im\lambda\,(U,W)$ to the right-hand side
and apply Step~1 with the parameter $\Re\lambda$. By $|\Im\lambda|\le\epsilon\sqrt{\nu/L}$, we get
\[
 B_0M\le C(F+L|\Im\lambda|M)\le CF+C\epsilon B_0M .
\]
Taking $C\epsilon\le1/2$, we have $B_0M\le2CF$, so that the
estimate for $\phi'$ holds with data of norm at most $(1+2C\epsilon)F$.
The coefficient $B$ of \eqref{engwk:forced} satisfies
$B_0\le B\le B_0+(\nu L^2|\Im\lambda|)^{1/3}\lesssim B_0$,
since $(\nu L^2|\Im\lambda|)^{1/3}\lesssim\sqrt{\nu L}\le B_0$.

\emph{Step 3. Existence.} For fixed parameters, $S$ and $T$ have the
same Dirichlet domain
\[
 \mathcal D_n=\{v:v(r)e^{in\theta}\in H^2(D)\cap H^1_0(D)\}.
\]
Indeed, their first-order terms relative to $\Delta_{n,l}$ are
$\pm2L^2\kappa^{-2}x\cdot\nabla_x$ on the disk, with $x$ the transverse
variable. Coercivity and Dirichlet regularity give bounded inverses
from $L^2(r\,dr)$ to $\mathcal D_n$. Subtracting the second equation
from the first, the diffusion part in $(U-W,W)$ is
\[
 \nu\begin{pmatrix}-S&0\\-T&-T\end{pmatrix}
 \begin{pmatrix} U-W\\ W\end{pmatrix}
 +\nu\begin{pmatrix} C_0W\\0\end{pmatrix}.
\]
The triangular operator is invertible.
The potential, $C_0$ and $\kappa^{-2}T_D^{-1}$ are compact from
the Dirichlet operator domains to $L^2(r\,dr)$ by the compact embedding
of the form domain on the disk. By the a priori estimate, the system is injective and therefore
surjective. This completes the proof of Proposition~\ref{rw11:forced}.
\end{proof}

\subsection{Wall layers on the causal Laplace half-plane}
\label{engwo:sec}
For the Laplace inversions in the evolution problem of Part~II, we need the wall-layer estimates in
 a half-plane, uniformly as \(\Re z\to+\infty\).
Let $L=|l|\ge\ell_0$, $\WallDistance=1-r$ and $\tau=\nu/L$. By conjugation, we may assume $l=L$.
In the non-axisymmetric problem, we take $K=T$, $j=s\in[1/2,1)$,
$N=|n|\ge1$, $p=(N^2+L^2)^{1/2}$ and $k^2=N^2/r^2+L^2$ as in
Section~\ref{engwk:sec}. For the axisymmetric poloidal variable, we take
$K=\AxisPoloidalOp$, $N=1$ and $j=s-1$, and in this case,
the factor $\kappa=(1+L^2r^2)^{1/2}$ is equivalent to $1+Lr$.
Let $u$ and $V$ be the regular solutions of
\[
 [-\nu K+z+il(1-r^2)]u=0,\quad u(1)=1,\qquad
 KV=u,\quad V(1)=0,\qquad \Re z\ge-\epsilon\sqrt{\nu L}.
\]
We denote $A_z=p+\tau^{-1/3}+\sqrt{|z|/\nu}$, $D_k=(\partial_r,k)$ and
$\|g\|_j^2=\int|g|^2r^{1-2j}dr$.

\begin{proposition}[Scalar wall data on a Laplace half-plane]\label{rw11:laplace}
Let $1/2\le s<1$ and $\ell_0>0$. There are $\nu_0,\epsilon>0$ such that, in both cases, for $0<\nu\le\nu_0$ and $\Re z\ge-\epsilon\sqrt{\nu L}$,
\begin{align}
 |V'(1)|&\asymp A_z^{-1},\qquad
 \int_0^r |u(t)|^2t\,dt\le C A_z^{-1}e^{-cA_z(1-r)},\label{engwo:mass}\\
 \|\WallDistance^m u\|_j+p^{-1}\|\WallDistance^m ku\|_j&\lesssim_m A_z^{-m-1/2},\qquad
 \|\WallDistance^m u'\|_j\lesssim_m A_z^{1/2-m},\qquad m\ge0,\label{engwo:mom}\\
 \|D_k u\|_{j,r<1/2}&\lesssim A_z^{-1/2}e^{-cA_z},\qquad
 \|\sqrt\kappa D_kV\|_j\lesssim_s \sqrt p\, A_z^{-3/2}.\label{engwo:inner}
\end{align}
\end{proposition}
In the axisymmetric case, the weights $\sqrt\kappa$ in \eqref{engwo:inner} for the two
definitions of $\kappa$ are equivalent. On the line
$z=-\gamma+i\omega$ with $0\le\gamma\le\epsilon\sqrt{\nu L}$, we can replace
$A_z$ by $p+\tau^{-1/3}+\sqrt{|\omega|/\nu}$, since the difference is at most $\sqrt{\gamma/\nu}\lesssim\tau^{-1/4}$.

\begin{lemma}[The shifted wall moment]\label{rw11:shift}
Under the assumptions of Proposition~\ref{rw11:laplace}, the estimates \eqref{engwo:mass} hold.
\end{lemma}
\begin{proof}
\emph{Step 1. The mass.} Let
$\lambda=1-iz/L$. For the problem with homogeneous wall data, the real part contains the additional nonnegative term $(\Re z)_+\|u\|^2$ on the left-hand side, and the negative part of $\Re z$ contributes at most $\epsilon\sqrt{\nu L}\|u\|^2$ on the right-hand side. The imaginary
part is unchanged. Therefore, the estimate of Lemma~\ref{rw11:disk} on the disk of radius $s$ holds with
$D_s+(\Re z)_+$ in place of $D_s$. In the proof of Lemma~\ref{rw11:mass}, we now take
\[
 \gamma_s^2=k(s)^2+[z+iL(1-s^2)]/\nu+
       \tau^{-2/3}{\bf1}_{|1+\Im z/L-s^2|<1/16}.
\]
The negative part of $\Re\gamma_s^2$ is at most
$\epsilon\tau^{-1/2}$, so that the root with positive real part satisfies $\Re\gamma_s\asymp|\gamma_s|\asymp A_s$ with
$A_s=p+\tau^{-1/3}+\sqrt{|z+iL(1-s^2)|/\nu}$. The residual of the lift
satisfies the same bound as in the proof of Lemma~\ref{rw11:mass}, since the constant $z$ cancels in the difference
of the coefficients at $r$ and $s$.
The additional contribution to $\nu A_s$ is $O(\sqrt{\nu(\Re z)_+})$,
which is bounded by $C(\nu p^2+(\Re z)_+)$. Integrating
$M'(s)\gtrsim A_s M(s)$ over $1/2\le s\le1$, we obtain the second estimate in \eqref{engwo:mass}
for $r\ge1/2$. By monotonicity, it holds for $r<1/2$ after reducing the constant in the exponential. For $K=\Delta_{1,l}$, the same proof applies, where the diffusion in
$r\,dr$ has no additional drift and $k\ge1/r$.

\emph{Step 2. The slope.} For the lower bound, we use \eqref{engwk:green} and the compactness
argument in the proof of Lemma~\ref{rw11:scalar}. For $K=\Delta_{1,l}$, the factor in Green's formula is
$rH(r)$, where $H=I_1(Lr)/I_1(L)$ is the regular solution of $KH=0$ with
$H(1)=1$. In the two cases, the respective Green factors satisfy
\[
 \frac{p^2 r}{\kappa^2}H(r)\longrightarrow e^{-\alpha y}
 \quad(K=T),\qquad
 rH(r)\longrightarrow e^{-\alpha y}
 \quad(K=\Delta_{1,l})
\]
locally uniformly in $y=A_z(1-r)$, where $\alpha=\lim p/A_z$.
In the limiting Airy equation, the real constant is $\alpha^2+q$ with
$q=\lim\Re z/(\nu A_z^2)\ge0$, since
$(\Re z)_-/(\nu A_z^2)\le\epsilon\tau^{-1/2}A_z^{-2}
\le\epsilon\tau^{1/6}$. Let
$b=\lim\Im z/(\nu A_z^2)$ and $c=\lim 2/(\tau A_z^3)$. Then
$\alpha+(b^2+q^2)^{1/4}+(c/2)^{1/3}=1$. As in the proof of
Lemma~\ref{rw11:scalar}, along the chosen subsequence we obtain
\[
 A_z V'(1)\longrightarrow\int_0^\infty e^{-\alpha y}v(y)\,dy\ne0,\qquad
 -v''+[\alpha^2+q+i(b+cy)]v=0,\quad v(0)=1 ,
\]
by Lemma~\ref{rw11:limit}. This excludes a sequence with $A_z|V'(1)|\to0$.

For the upper bound, we sum the exponential bound for the mass over collars of
width $A_z^{-1}$ in Green's identity. The part on $r<1/2$ contains at most
the additional factor $p^2$ and is exponentially small.
\end{proof}

\begin{lemma}[Two weighted Dirichlet estimates]\label{note:wallhigh}
Let $d\sigma_j=r^{1-2j}dr$ and $P_z=-\nu K+z+il(1-r^2)$.
For regular $w$ with $w(1)=0$, we have
\begin{equation}
 -\Re\int_0^1 Kw\,\bar w\,\kappa\,d\sigma_j
 \ge c_s\|\sqrt\kappa D_kw\|_j^2 .
 \label{note:wallhigh:ell}
\end{equation}
If $P_zw=g_1'+g_2$ with $z$ as in Proposition~\ref{rw11:laplace},
then at every axial frequency,
\begin{equation}
 \nu\|D_kw\|_j\lesssim_s\|(g_1,g_2/k)\|_j .
 \label{note:wallhigh:dual}
\end{equation}
\end{lemma}
\begin{proof}
\emph{Step 1. The elliptic form.} Let $\theta=L^2r^2/\kappa^2$, and let $h=\theta$ for $K=T$ and $h=0$ for
$K=\Delta_{1,l}$. Then $K=\partial_r^2+(1-2h)r^{-1}\partial_r-k^2$
and $r\kappa'/\kappa=\theta$. For $e=0,1$, integrating by parts, we have
\begin{align*}
 -\Re\int_0^1 Kw\,\bar w\,\kappa^e d\sigma_j
 &=\int_0^1\kappa^e\left(|w'|^2+k^2|w|^2+
       2\frac{h+e\theta/2-j}{r}\Re(w'\bar w)\right)d\sigma_j .
\end{align*}
Here the boundary term at $1$ vanishes by $w(1)=0$, and the one at $0$ by the regularity
($w=O(r^N)$ and $N>j$). By density, the formula holds on the form domain.
Since $kr=\kappa=N/\sqrt{1-\theta}$, for $e=0,1$, we have
\[
 \frac{|h+e\theta/2-j|}{\kappa}\le\max(s,3/4)<1 .
\]
Indeed, for $K=T$, the negative part of $h+e\theta/2-s$ is at most $s$, and
its positive part divided by $\kappa$ is at most $1/2$ for $\theta\le2/3$
and at most $1/\sqrt{3}$ for $\theta\ge2/3$. For $K=\Delta_{1,l}$, the
ratio is at most $(1+\theta)\sqrt{1-\theta}/2$, which is bounded by $3/4$
for $\theta\le1/2$ and by $1/\sqrt{2}$ for $\theta\ge1/2$.
By $2k|w'||w|\le|w'|^2+k^2|w|^2$, we obtain the lower bound for the form
for $e=0,1$, and in particular \eqref{note:wallhigh:ell}.

\emph{Step 2. The dual estimate.} For $\mu=\nu L^2\le2$ and $-\epsilon\sqrt{\nu L}\le\Re z<0$,
we give the energy argument for both operators, also used in
\eqref{engt:weak} and \eqref{engax:weak}. For $F=g_1'+g_2$ and a real Lipschitz function $\chi$ with
$|\chi|\le1$, integrating by parts and using $k\ge1/r$, we have
\[
 |\langle F,w\rangle_j|+|\langle F,\chi w\rangle_j|
 \lesssim_s\|(g_1,g_2/k)\|_j
       (\|D_kw\|_j+\|\chi' w\|_j).
\]
Let $\xi=1+\Im z/L$, $R^2=\min(1,\max(0,\xi))$ and
$\eta^3(R+\eta)=\nu/L$. Set
\[
 D=\|D_kw\|_j,\quad M=\|w\|_j,\quad G=\|(g_1,g_2/k)\|_j,\qquad
 \Gamma=\nu/\eta^2=L\eta(R+\eta)\ge\sqrt{\nu L}.
\]
Choose $\chi$ so that $\chi(r)(\xi-r^2)\ge0$, with
$\chi(r)=\operatorname{sgn}(\xi-r^2)$ for $|r-R|>\eta$ and
$|\chi'|\lesssim1/\eta$. For $\xi\notin(0,1)$ use the constant sign.
The real part against $w$ and the imaginary part against $\chi w$ give
\begin{align*}
 c_s\nu D^2&\lesssim_s GD+\epsilon\Gamma M^2,\\
 \Gamma\|w\|_{j,|r-R|>2\eta}^2
 &\lesssim_s (G+\nu D)(D+\eta^{-1}M).
\end{align*}
If $R>8\eta$, averaging the integral of $w'$ from
$(R-4\eta,R-2\eta)$ gives
\[
 \|w\|_{j,|r-R|<2\eta}^2\lesssim_s
 \|w\|_{j,R-4\eta<r<R-2\eta}^2+\eta^2D^2 .
\]
For $R\le8\eta$ the left-hand side is at most $100\eta^2D^2$
since $k\ge1/r$. By $\Gamma\eta^2=\nu$ and Young's inequality,
\[
 \Gamma M^2\lesssim_s\nu D^2+G^2/\nu,\qquad
 \nu D^2\lesssim_s GD+\epsilon(\nu D^2+G^2/\nu).
\]
Taking $\epsilon$ small yields \eqref{note:wallhigh:dual}.
For $\Re z\ge0$, the lower bound for the form with $e=0$ suffices.
For $\mu>2$, by $k\ge L$, we have
\[
 (\Re z)_-\|w\|_j^2\le
 \epsilon\frac{\sqrt{\nu L}}{\nu L^2}\,\nu\|kw\|_j^2
 =\epsilon\nu^{1/4}\mu^{-3/4}\,\nu\|kw\|_j^2 .
\]
We choose $\nu_0\le1$ and $\epsilon$ small enough so that the last coefficient
is at most $c_s/2$. Taking the inner product of $P_zw$ with $w$ and integrating $g_1'$
by parts, we obtain
\begin{align*}
 \tfrac12 c_s\nu\|D_kw\|_j^2
 &\le\Re(P_zw,w)_j\\
 &\le\left|\int_0^1\left[-g_1\left(\bar w'
                +\tfrac{1-2j}{r}\bar w\right)
                +(g_2/k)k\bar w\right]d\sigma_j\right|\\
 &\le C_s\|(g_1,g_2/k)\|_j\|D_kw\|_j ,
\end{align*}
where we used $k\ge1/r$. This proves \eqref{note:wallhigh:dual}.
\end{proof}

\begin{lemma}[Weighted derivatives at the axis and the wall]\label{rw11:weights}
In both cases of Proposition~\ref{rw11:laplace}, the estimates \eqref{engwo:mom} and the first estimate in \eqref{engwo:inner} hold. In addition, for $a\ge0$ and any integer $d\ge0$,
\[
 \|\partial_r^d u\|_{L^2(\{a<A_z(1-r)<a+1,\ 1/2<r<1\})}
 \le C_{d,s} A_z^{d-1/2}(1+a)^d e^{-c a}.
\]
\end{lemma}
\begin{proof}
\emph{Step 1. The inner estimate.} For a cutoff $\chi$ equal to one on $r<1/2$
and to zero on $r>3/4$, $\chi u$ has zero wall value. We write the source as
\[
 P_z(\chi u)=-\nu[K,\chi]u=-\nu(2\chi'u)'-\nu(b_K\chi'-\chi'')u ,
\]
where $b_K$ is the drift coefficient of $K$, bounded on the fixed annulus.
Since $k\ge1/r$, the flux norm of the right-hand side is
$O(\nu\|u\|_{1/2<r<3/4})$. By \eqref{note:wallhigh:dual},
\[
 \|D_ku\|_{j,r<1/2}\lesssim_s\|u\|_{1/2<r<3/4}
 \lesssim A_z^{-1/2}e^{-cA_z},
\]
which gives the first estimate in \eqref{engwo:inner}.

\emph{Step 2. The derivative.} We subtract a smooth lift supported on $0\le \WallDistance<2/A_z$. Its residual
is $O(\nu A_z^2)$, since $L/A_z\lesssim\nu A_z^2$, and
its primitive taken from the axis is supported on the same collar and is
$O(\nu A_z)$. Therefore, the flux norm is $O(\nu A_z^{1/2})$, and by \eqref{note:wallhigh:dual},
$\|D_k u\|_j\lesssim A_z^{1/2}$.

For each outer collar $a/A_z<\WallDistance<(a+1)/A_z$ with $a\ge2$ and $r>1/2$, we
choose a cutoff equal to one there, with derivative $O(A_z)$ supported in a
neighboring collar. Taking the real part of the inner product of the equation with the squared cutoff times $u$, we get
the local estimate
\[
 \|D_k u\|_{2,\mathrm{collar}}
 \le C_s(A_z+\sqrt{(\Re z)_-/\nu})\|u\|_{2,\mathrm{enlarged\ collar}}
 \le C_s A_z^{1/2} e^{-c a},
\]
which also holds on a small fixed enlargement of the outer half.
Here the square root is at most $C A_z$. By this estimate,
the inner estimate and the bound on the first two collars, we obtain the derivative
moments in \eqref{engwo:mom}. The mass moments follow from
\eqref{engwo:mass}, where $k\lesssim p$ on the outer half and the inner part of
$ku$ is bounded by \eqref{engwo:inner}. In particular, by interpolation and by summing over the same collars, we have
\[
\|u\|_{L^\infty(1/2,1)}\lesssim1,\qquad
\|u\|_{L^1(1/2,1)}\lesssim A_z^{-1} .
\]

\emph{Step 3. The higher derivatives.} Differentiating the scalar equation repeatedly, we get
\[
 \|\partial_r^d u\|_{2,\mathrm{collar}}
 \lesssim_d A_z^{d-1/2}(1+a)^d e^{-ca},\qquad d=0,1,\ldots .
\]
Indeed, for the complex coefficient $a_z(r)=(z+iL(1-r^2))/\nu$,
\[
 |a_z|\lesssim (1+a)A_z^2,\qquad
 a_z'=-2iLr/\nu,\qquad a_z''=-2iL/\nu,\qquad
 L/\nu=\tau^{-1}\le A_z^3 .
\]
All higher derivatives of $a_z$ vanish. The derivatives of the
drift coefficient and of $k^2$ are bounded by $C_d$ and $C_dp^2$ on $r>1/2$.
On the collar adjacent to the wall, we use the global bound for the first derivative in the same equation.
\end{proof}

\begin{proof}[Proof of Proposition~\ref{rw11:laplace}]
By Lemmas~\ref{rw11:shift} and~\ref{rw11:weights}, we have the estimates for $u$. It remains to estimate
$\WeightedGradient(V)=\|\sqrt\kappa D_kV\|_j$.
By \eqref{note:wallhigh:ell} and $KV=u$, we have
$c_s \WeightedGradient(V)^2\le|\int_0^1\kappa u\bar V\,d\sigma_j|$ at every axial frequency.
The integral over $r<1/2$ is at most $C\|u\|_{j,r<1/2}\WeightedGradient(V)$, since
$\sqrt\kappa/k\le1$. On the outer half, by Hardy's inequality at the wall, we have
$\|V/\WallDistance\|_2\le C p^{-1/2}\WeightedGradient(V)$ and
$\|\WallDistance u\|_2\lesssim A_z^{-3/2}$. Therefore,
\[
 c_s \WeightedGradient(V)^2
 \le C_s\big(A_z^{-1/2}e^{-cA_z}+\sqrt p\,A_z^{-3/2}\big)\WeightedGradient(V),
\]
which gives the second estimate in \eqref{engwo:inner}.
\end{proof}

The resolvent with zero wall values is analytic in $z$ by the resolvent identity, and therefore
the normalized lift is analytic. By the lower bound for $|V'(1)|$, we can divide the lift by its wall derivative in the open half-plane. By \eqref{engwo:mass}--\eqref{engwo:inner}, the result grows at most polynomially in $A_z$ up to the boundary line. This allows the shift of the contour in the Laplace inversion, which is used for the bound \eqref{engt:unit} of the solution with unit slope, for the bound on overlapping collars in Part~II and for the axisymmetric moments \eqref{engax:wallmom}.

\section[Fourth-order forcing near the wall]{Fourth-order forced estimates in the transition strip}
\label{engvp:section}

Let $l\ne0$, $L=|l|\ge\ell_0$, $n\ge1$ and $1/2\le s<1$.
The critical circle $r^2=\Re\lambda$ approaches the wall as
$d=1-\Re\lambda$ decreases. In this section, we assume that
\[
 0<\nu\le\nu_0,\quad \nu L^2\le2,\quad
 \delta=(\nu/L)^{1/3}\le d\le c_0<1/4,\quad
 |l\Im\lambda|\le\epsilon\sqrt{\nu L}.
\]
Let $\SquaredWallDistance=1-r^2$, $y=r^2-\Re\lambda=d-\SquaredWallDistance$, $V=il(\lambda-r^2)$ and
\begin{gather*}
 \kappa=(n^2+L^2r^2)^{1/2},\quad k=\kappa/r,\quad p=\kappa(1),
 \quad D_k=(\partial_r,k),\quad c=4n^2/\kappa^2,\\
 q=p+d^{-1},\quad\widetilde q=k+d^{-1},\quad a=q\delta,\quad
 A=\sqrt{\nu Lp},\quad h=(\delta^3/d)^{1/2}.
\end{gather*}
The length scale at the wall and the coefficient of the wall derivative are
$H=(p+\delta^{-1}+h^{-1})^{-1}$ and $\Gamma=\nu b H^{-3/2}$ with
$b=\min(1,a^{3/4})$. We also use $a_0=\min(1,a)$, $\|u\|_s^2=\int_0^1 |u|^2r^{1-2s}dr$
and $\|u\|_*=\|u\|_0$. For functions regular at the axis, let
\begin{align*}
 T&=\frac{\kappa^2}{r}\partial_r\left(\frac r{\kappa^2}\partial_r\right)-k^2,
 &\mathcal H&=\partial_r^2-r^{-1}\partial_r-n(n-2)r^{-2}-L^2,\\
 W&=T\phi,\qquad U=\mathcal H\phi,
 &P_0\phi&=-\nu TU+VW,\qquad\mathcal P\phi=P_0\phi+ilc\phi .
\end{align*}
We denote by $T_D^{-1}$ the regular inverse of $T$ with zero Dirichlet value.
Throughout this section the forced fourth-order problems have the
auxiliary boundary conditions $\phi(1)=W(1)=0$. We do not impose
$U(1)=0$.

Let $0\le\theta_0\le1$ be a fixed smooth cutoff equal to one on
$[-1/4,1/4]$ and supported in $(-1/3,1/3)$, and let
\begin{gather*}
 \theta=\theta_0(y/d),\qquad
 \rho=\min\{1,(Lq/\nu)^{1/4}(1-r+\sqrt{\nu q/L})\},\\
 m(\eta)=\frac{q}{\sqrt{q^2+\min\{\delta^{-1},(\operatorname{sgn}(l)\eta)_+\}^2}},
 \qquad B(u)=\|\rho(1-\theta)u\|_s+\|m\widehat{\theta u}\|_2 .
\end{gather*}
We use $\widehat f(\eta)=\int_{\mathbb R}e^{-iy\eta}f(y)\,dy$
after extension by zero from the critical annulus, and $M$ denotes this
Fourier multiplier. For sources without a derivative, let
\[
 N(F)=\|\kappa^{-1}(\partial_r,\widetilde q)F\|_*,\qquad
 R_0(F)=\delta q\|F/\kappa\|_s,\qquad
 R_1(F)=\delta^{3/2}\sqrt p\,N(F).
\]
\begin{proposition}[Auxiliary poloidal resolvent]\label{rw12:forced}
Let $c_0,\nu_0,\epsilon>0$ be sufficiently small. If
$G=j_1'+j_2+F_0+F_1$ and the three norms of the sources on the right-hand side of
\eqref{rw12:graph} are finite, then $\mathcal P\phi=G$ with
$\phi(1)=T\phi(1)=0$ has a unique regular solution. This solution
can be written as $\phi=\phi_1+\phi_2$ with $\phi_1(1)=\phi_2(1)=0$ and $\operatorname{supp}\phi_2\subset[1/2,1]$ such that
\begin{align}
 &\nu\{B(W')+\|\widetilde qW\|_s\}+\Gamma|\phi'(1)|
    +A(\|D_k\phi_1\|_*+q\|\phi_1\|_s)+L\delta q\|\phi_2\|_s\notag\\
 &\hspace{20mm}\le C_{s,\ell_0}\{B(j_1,j_2/k)+R_0(F_0)+R_1(F_1)\}.
 \label{rw12:graph}
\end{align}
For data in the completed spaces, the terms with $\phi_1$ and $\phi_2$ are understood as the infimum over all such decompositions. The wall values of $F_0$ and $F_1$, when they are defined, can be arbitrary.
\end{proposition}
Near $r=0$, we use the viscous estimate \eqref{engin:visc}. The term $\Gamma|\phi'(1)|$ in \eqref{rw12:graph} is used for the numerator in the no-slip correction of Section~\ref{engv:coupling}.

\subsection{Ordinary sources and the curvature term}

\begin{lemma}[Energy and critical-layer mass]\label{rw12:energy}
Let $P_0\phi=j_1'+j_2+g$,
$S=\|(j_1,j_2/k)\|_s$ and $G=\|g\|_s$. Then
\begin{equation}
 \nu(\|D_k(U,W)\|_s+\delta^{-1}\|W\|_s)\lesssim S+\delta G .
 \label{engvp:basic}
\end{equation}
The same estimate holds for $U=W$, and it also holds for $s=0$.
\end{lemma}

\begin{proof}
Let $D_0=\|D_k(U,W)\|_s$ and $J=\delta^{-1}\|W\|_s$. We take the real part of the inner product of the equation with $W$ times the coercive weight in \eqref{engin:visc}. For the imaginary part, since $\Im V=-ly$, we multiply this function by a smooth approximation of $-\operatorname{sgn}(l)\operatorname{sgn}(y/\delta)$ which is constant on each side for
$|y|\ge\delta$. By the one-dimensional interpolation inequality on the outer annulus,
with extension by zero beyond the wall, we have
\[
 \|W\|_{s,|y|<\delta}^2\lesssim\delta\|W\|_sD_0 .
\]
The derivative of the approximate sign contributes at most $CJ$ to the norm of this function. Therefore, the real and imaginary parts give
\begin{align*}
 c\nu D_0^2&\le C S D_0+\delta GJ+C\nu\epsilon\sqrt\delta\,J^2,\\
 \nu J^2&\le C(S+\delta G+\nu D_0)(D_0+J).
\end{align*}
Let $P=(S+\delta G)/\nu$ and
$e=\epsilon\sqrt\delta$. By the second inequality, we have
$J^2\le C(P+D_0)(D_0+J)$, and therefore
\[
 J^2\le \tfrac12 J^2+C_1(P+D_0)^2.
\]
Substituting this into the first inequality, dividing by $\nu$ and using Young's inequality, we get
\[
 cD_0^2\le C P(D_0+J)+CeJ^2
 \le(c/2+C_2 e)D_0^2+C_3(1+e)P^2 .
\]
Taking $\epsilon$ small enough so that $C_2e\le c/4$, we obtain $D_0+J\le C P$.

For $U=W$, the ratio of the drift term to $k$ is at most $|s-L^2r^2/\kappa^2|/\kappa\le s$
for $s\ge1/2$. For $s=0$, it is at most
$L^2r^2/\kappa^3\le2/(3\sqrt3\,n)<1$. Therefore, the same proof applies to the second-order operator.
\end{proof}

Let $\mathcal E(\phi)=\|D_k\phi\|_s+q\|\phi\|_s$ and
\[
 \mathcal N(\phi;U)=A\mathcal E(\phi)
       +\nu\big(\|D_k(U,W)\|_s+\delta^{-1}\|W\|_s\big).
\]

\begin{lemma}[Elliptic duality for divergence data]\label{rw12:dual}
Let $P_0\phi=j_1'+j_2$ and $S=\|(j_1,j_2/k)\|_s$. Then
\begin{equation}
 A\mathcal E(\phi)+\nu(\|D_k(U,W)\|_s+\delta^{-1}\|W\|_s)\lesssim S .
 \label{engvp:ordinary}
\end{equation}
The same estimate holds if $U$ is replaced by $W$ in the equation and on the left-hand side.
\end{lemma}

\begin{proof}
\emph{Step 1. Reduction.} By the coercivity of $-T$, the gradient of $\phi$ is bounded by the inner product of $W$ with $\phi$, and by duality,
$\|\phi\|_s$ is bounded by means of $T_D^{*,s}$. Therefore, it suffices
to estimate $\langle W,g\rangle_s$ for
\[
 g\in\{v:v(1)=0,\ \|D_k v\|_s\le1\}
 \quad\text{or}\quad
 g=q(T_D^{*,s})^{-1}z,\qquad \|z\|_s=1.
\]
The functions in the first family satisfy $|g|\lesssim p^{-1/2}$ on the outer annulus by interpolation.
Those in the second family satisfy $\|D_k g\|_s\lesssim q/p$, and on the outer annulus,
\begin{equation}
 |g'|+p|g|\lesssim q/\sqrt p,\qquad
 |g|\lesssim(q/\sqrt p)\min(\SquaredWallDistance,p^{-1}).\label{engvp:tests}
\end{equation}
Indeed, by the adjoint equation on the outer annulus, $\|g''\|_2\lesssim q$, and
the wall trace is zero. If $pd\ge1$, then $q\le2p$, and it suffices to consider the first family.

\emph{Step 2. The bounds for $g$.} Let $\chi$ be a smooth even cutoff in $y/\delta$ with $\chi=0$ for
$|y|<\delta/8$ and $\chi=1$ for $|y|>\delta/4$. For $p\delta\le1$, both families satisfy
\begin{equation}
 \|g\|_{s,|y|<\delta}\lesssim\sqrt{\delta/p},\qquad
 \|D_k(\chi g/\bar V)\|_s\lesssim(L\delta^{3/2}\sqrt p)^{-1}.
 \label{engvp:ordinarydual}
\end{equation}
For the first family, this follows from $\int_{|y|>\delta/8}y^{-4}dy
\lesssim\delta^{-3}$. For the second with $pd<1$, by
$|g|\lesssim q(d+|y|)/\sqrt p$, the norm on the outer annulus is at most
$Cq(\delta^{-1/2}+d\delta^{-3/2})/(L\sqrt p)$, and the norm on the inner disk is at most $Cq/(Lp)$.

\emph{Step 3. The estimate.} Let $v=\chi g/\bar V$ and $d\mu_s=r^{1-2s}dr$. Since $V\bar v=\chi\bar g$, by the equation, we have
\[
 \langle W,g\rangle_s
  =\langle W,(1-\chi)g\rangle_s+
     \langle j_1'+j_2+\nu TU,v\rangle_s .
\]
For $v(1)=0$ and regular functions, integrating by parts, we also have
\begin{align*}
 \langle j_1',v\rangle_s
  &=-\int_0^1 j_1\big(\overline{v'}+(1-2s)\bar v/r\big)\,d\mu_s,\\
 \langle TU,v\rangle_s
  &=-\int_0^1(U'\overline{v'}+k^2U\bar v)\,d\mu_s
    +2\int_0^1(s/r-L^2r/\kappa^2)U'\bar v\,d\mu_s .
\end{align*}
These identities hold first for smooth $j_1$ supported away from the axis
and then by approximation. By $1/r\le k$,
\eqref{engvp:ordinarydual} and Lemma~\ref{rw12:energy}, we obtain
\begin{align*}
 |\langle W,g\rangle_s|
 &\lesssim \sqrt{\delta/p}\,\|W\|_s
        +\frac{S+\nu\|D_k U\|_s}{L\delta^{3/2}\sqrt p} \\
 &\lesssim S\left(\frac{\delta^{3/2}}{\nu\sqrt p}
                +\frac1{L\delta^{3/2}\sqrt p}\right)
 =2S/A
\end{align*}
for $p\delta\le1$, where we used $\nu=L\delta^3$.
If $p\delta\ge1$, we have $q\asymp p$ and
$\mathcal E(\phi)\lesssim p^{-1}\|W\|_s$. In both cases, the lemma follows from
Lemma~\ref{rw12:energy}.
\end{proof}

\begin{lemma}[Cancellation in the differentiable source moment]\label{wd:dualmoment}
Let $p\delta\le1$, $N=N(F)$, and let $g$ belong to one of the two families in the proof of Lemma~\ref{rw12:dual}.
With the even cutoff $\chi(y/\delta)$ used there, we have
\[
             |\langle F,\chi g/\bar V\rangle_s|\lesssim N/L .
\]
\end{lemma}
\begin{proof}
\emph{Step 1. The critical interval.} Let $I=(-c/q,c/q)$ with $0<c<1/8$, so that $I$ lies inside the pipe.
Let $b_0=\Im\lambda$ and
$A(y)=\tfrac12 r^{-2s}F(r)\overline{g(r)}$. Then
\[
 \frac{l}{V}=\frac{iy-b_0}{y^2+b_0^2},\qquad
 l\!\int_I\frac{\chi A(y)}{V}\,dy=
 A(0)\!\int_I\frac{\chi(iy-b_0)}{y^2+b_0^2}\,dy+
 \int_I\frac{\chi(iy-b_0)[A(y)-A(0)]}{y^2+b_0^2}\,dy .
\]
For $b_0=0$, the cutoff removes the singularity. Since $\chi$ is even, the odd part of the first
integral vanishes, and $\int_{\mathbb R}|b_0|(y^2+b_0^2)^{-1}dy=\pi$
for $b_0\ne0$. For the second integral, on $I$, we have
\begin{align*}
 |F(0)|&\lesssim pN/\sqrt q,
 & |F(y)-F(0)|&\lesssim pN\sqrt{|y|},\\
 |g(y)|&\lesssim p^{-1/2},
 & |g(y)-g(0)|&\lesssim
 \begin{cases}\sqrt{|y|},&\text{energy test},\\
 q|y|/\sqrt p,&\text{adjoint test when }pd<1.
 \end{cases}
\end{align*}
Since $r^{-2s}$ has a bounded derivative on $I$, we get $|A(0)|\lesssim
\sqrt{p/q}\,N$ and
\[
 \int_I\frac{|A(y)-A(0)|}{|y|}\,dy
 \lesssim N\big(\sqrt{p/q}+p/q\big)\lesssim N .
\]
If $pd\ge1$, the second family satisfies the bounds of the first up to a constant.

\emph{Step 2. The remaining set.} On the outer annulus outside $I$, we have
$\|F\|_2\lesssim pN/q$ and $\|g/y\|_2\lesssim q/p$.
For the first family, the second bound follows from $|g|\lesssim p^{-1/2}$ and
$\int_{|y|>c/q}|y|^{-2}\,dy\lesssim q$. For the second family, we
use \eqref{engvp:tests} on $c/q<|y|<d/2$ and Hardy's inequality at the wall elsewhere.
On the fixed inner disk, we have $|V|\gtrsim L$ and
\[
 \|r^{-s}(\kappa/\widetilde q)g\|_s\lesssim
 (p/q)\|g/r\|_s\lesssim1.
\]
By the Cauchy--Schwarz inequality on these two sets, we obtain the estimate.
\end{proof}

\begin{lemma}[Strong source bounds for scalar Dirichlet vorticity]\label{wd:scalarstrong}
Let $(-\nu T+V)W=F$ with $W(1)=0$, and let $\psi=T_D^{-1}W$. Then
$\mathcal N(\psi;W)\lesssim\min(R_0(F),R_1(F))$.
\end{lemma}
\begin{proof}
\emph{Step 1. The case $p\delta\ge1$.} Let $N=N(F)$.
By $\kappa\le p$, $\|F\|_s\le\|F/r\|_*\le N$,
the real part of the equation and $q\asymp p$, we have
\[
 \mathcal N(\psi;W)\lesssim \nu\|D_k W\|_s
 \lesssim p^{-1}\|F\|_s\lesssim\min(R_0(F),R_1(F)).
\]

\emph{Step 2. The bound by $R_0$.} Let $p\delta\le1$ and $G=\|F\|_s$. By~\eqref{engvp:basic},
we have
\[
 \nu(\|D_k W\|_s+\delta^{-1}\|W\|_s)\lesssim\delta G,\qquad
 \nu\|W'\|_s\|W\|_s\lesssim G^2/L .
\]
Let $\alpha$ be a fixed cutoff equal to one for $r\le1/2$ and
zero for $r\ge2/3$. For $\xi=\alpha,1-\alpha$ put
\[
 F_\xi=(-\nu T+V)(\xi W)
 =\xi F-\nu\{2\xi' W'+(\xi''+c_T\xi')W\},\qquad
 c_T=r^{-1}-2L^2r/\kappa^2 .
\]
Thus $\|F_\xi-\xi F\|_s\lesssim\delta G$. On $\operatorname{supp}\alpha$
we have $-y\gtrsim1$. For $W_i=\alpha W$, multiply
$\langle F_\alpha,W_i\rangle_s$ by $1-i\eta\operatorname{sgn}(l)$
with small fixed $\eta>0$. Taking the real part and using the scalar
coercivity in Lemma~\ref{rw12:energy}, we get
\[
 \nu\|D_k W_i\|_s^2+L\|W_i\|_s^2\lesssim G\|W_i\|_s,\qquad
 L\|W_i\|_s+\sqrt{\nu L}\|D_k W_i\|_s\lesssim G .
\]
Here $|l\Im\lambda|/L\le\epsilon\delta^{3/2}$.
On the support of $W_o=(1-\alpha)W$, $dm_p=p^2r\,dr/\kappa^2$
is comparable to $r^{1-2s}dr$. Taking the imaginary part with
$yW_o$ in $dm_p$ and using $W_o(1)=0$, we obtain
\[
 L\|yW_o\|_s^2
 \lesssim G\|yW_o\|_s+\nu\|W_o'\|_s\|W_o\|_s
 \lesssim G\|yW_o\|_s+G^2/L .
\]
Together with the mass estimate this gives
$L\|(\delta+|y|)W\|_s\lesssim G$.

Let $g$ belong to one of the two families in the proof of Lemma~\ref{rw12:dual}. The norm of $g/(\delta+|y|)$ is
$O((p\delta)^{-1/2})$ for the first family. For the second with
$pd<1$, by \eqref{engvp:tests} on $|y|<d/2$ and Hardy's inequality at the wall elsewhere,
there is the additional term $Cq/p$. Since $A/L=\delta^{3/2}\sqrt p$, we get
\[
 \mathcal N(\psi;W)\lesssim
 \left(\delta+\frac{q\delta^{3/2}}{\sqrt p}\right)G
 \le C\delta q\big(p/q+\sqrt{p\delta}\big)\|F/\kappa\|_s
 \lesssim R_0(F).
\]

\emph{Step 3. The bound of $W$ by $R_1$.}
Since $G\le N$, the inner estimate of Step~2 gives
\[
 \nu(\|D_k W_i\|_s+\delta^{-1}\|W_i\|_s)
 \lesssim (\delta^{3/2}+\delta^2)N .
\]
On the outer annulus,
$\|F'\|_2+q\|F\|_2\lesssim pN$ and $\|F\|_\infty\lesssim pN/\sqrt q$.
Use the even cutoff $\chi$ of Lemma~\ref{rw12:dual} and set
$\zeta=(1-\alpha)\chi(y/\delta)\chi(\SquaredWallDistance/\delta)$,
$W_0=\zeta F/V$. The two strips removed from $W_o$ are disjoint since
$y+\SquaredWallDistance=d\ge\delta$. In particular $W_0(1)=0$ even if $F(1)\ne0$.
On the support of $\zeta$, we have $|V|\ge L|y|$, $|y|\ge\delta/8$
and $\|\zeta'\|_\infty\lesssim\delta^{-1}$. Therefore,
\begin{align*}
 W_0'&=\zeta F'/V+\zeta'F/V-\zeta FV'/V^2,\\
 L\|W_0\|_s&\lesssim\delta^{-1/2}\|F\|_{\infty,\mathrm{out}},\\
 L\|D_k W_0\|_s&\lesssim\delta^{-1}\|F'\|_{2,\mathrm{out}}
      +(\delta^{-3/2}+p\delta^{-1/2})\|F\|_{\infty,\mathrm{out}} .
\end{align*}
Here the powers of $\delta$ are the square roots of $\int_{|y|>\delta/8}y^{-2}\,dy$
and $\int_{|y|>\delta/8}y^{-4}\,dy$. Since $p\delta\le1$ and $\nu/L=\delta^3$, we get
\[
 \nu(\|D_k W_0\|_s+\delta^{-1}\|W_0\|_s)
 \lesssim (\delta^2p+\delta^{3/2}p/\sqrt q)N .
\]
For $e=W_o-W_0$ we have
\begin{align*}
 (-\nu T+V)e&=(1-\alpha-\zeta)F+(F_{1-\alpha}-(1-\alpha)F)+\nu TW_0,\\
 \delta\|(1-\alpha-\zeta)F\|_s&\lesssim\delta^{3/2}pN/\sqrt q,\qquad
 \delta\|F_{1-\alpha}-(1-\alpha)F\|_s\lesssim\delta^2 N .
\end{align*}
Only the last term in the equation requires a divergence estimate,
with flux norm at most $C\nu\|D_k W_0\|_s$. By \eqref{engvp:basic}
and the bound for $W_0$,
\[
 \nu(\|D_k W_o\|_s+\delta^{-1}\|W_o\|_s)
 \lesssim(\delta^2p+\delta^{3/2}p/\sqrt q)N .
\]
Keeping the inner contribution separate, we conclude that
\[
 \nu(\|D_k W\|_s+\delta^{-1}\|W\|_s)
 \lesssim\delta^{3/2}\sqrt p
 \left(p^{-1/2}+\sqrt{p\delta}+\sqrt{p/q}\right)N
 \lesssim R_1(F).
\]
The inner term cannot in general be dropped. Fix $n=1$ and $L$,
let $\lambda=1-\delta$, $\varepsilon=\delta^{3/2}$ and take
$W=\varphi(r/\varepsilon)$ with $0\ne\varphi\in C_c^\infty(1,2)$.
For $F=(-\nu T+V)W$, we have $|F|+\varepsilon|F'|\lesssim_{L,\varphi}1$,
so $N(F)\lesssim_{L,\varphi}1$. Yet
\[
 \nu\|D_k W\|_s\asymp_{L,\varphi,s}\delta^{3-3s/2},\qquad
 \delta^2p+\delta^{3/2}p/\sqrt q\asymp_L\delta^2 .
\]
For $s>2/3$ the first quantity exceeds every fixed multiple of the
second as $\delta\to0$.

\emph{Step 4. The bound of $\psi$ by $R_1$.} We use the decomposition of $\langle W,g\rangle_s$
in Step~3 of the proof of Lemma~\ref{rw12:dual}. The first term and the diffusion term are bounded by
\[
 \sqrt{\delta/p}\,\|W\|_s+\nu A^{-1}\|D_k W\|_s\lesssim R_1(F)/A .
\]
By Lemma~\ref{wd:dualmoment}, the remaining term is bounded by $CN/L
=C R_1(F)/A$. Taking the supremum over the two families, we obtain the
bound for $A\mathcal E(\psi)$.
\end{proof}

\begin{lemma}[Strong sources for the operator without curvature]\label{rw12:strong0}
If $P_0\phi=F$ and $W(1)=\phi(1)=0$, then
$\mathcal N(\phi;U)\lesssim\min(R_0(F),R_1(F))$.
\end{lemma}

\begin{proof}
Let $\psi$ be the function of Lemma~\ref{wd:scalarstrong} with
$(-\nu T+V)T\psi=F$ and $\psi(1)=T\psi(1)=0$, and let $\phi=\psi+e$.
Then
\[
 P_0 e=\nu T(\mathcal H-T)\psi,\qquad e(1)=Te(1)=0 .
\]
With $g=(\mathcal H-T)\psi$ and
$c_T=r^{-1}-2L^2r/\kappa^2$, we have
\[
 \nu Tg=(\nu g')'+\nu(c_Tg'-k^2g),\qquad
 \|(\nu g',\nu(c_Tg'-k^2g)/k)\|_s
 \lesssim\nu\|D_k g\|_s\lesssim\nu\|D_k T\psi\|_s .
\]
Here the last inequality follows from Lemma~\ref{rw12:axis} and $1/r\le k$.
(The proof of that lemma uses only the elliptic equation $T\psi=W$.) By Lemma~\ref{rw12:dual},
$\mathcal N(e;\mathcal H e)$ is bounded by the right-hand side.
Adding the bounds for $\psi$ and $e$ and using
$\|D_k\mathcal H\psi\|_s\le\|D_k T\psi\|_s+\|D_k g\|_s$, we obtain the lemma.
\end{proof}

\begin{lemma}[Comparison with the wall endpoint]\label{rw12:endpoint}
Let $P$ be an upper bound for $p$. Let $E=H^1_{k,0}$ with the norm
$\|D_k\cdot\|_*$, $\tau=\operatorname{sgn}l$, $\mathscr S=LP_0^{-1}$ and
$\mathscr S_e f=T_D^{-1}(f/[i\tau \SquaredWallDistance])$. For every $f\in E$,
\begin{equation}
 \|(\mathscr S-\mathscr S_e)f\|_E\le C_{P}d\|f\|_E .
 \label{engvp:enddiff}
\end{equation}
\end{lemma}

\begin{proof}
\emph{Step 1. The approximate solution.} By homogeneity, let $\|f\|_E=1$, and let $\phi=\mathscr S f$. On $|y|<d/2$, we have
$|f|\lesssim\sqrt d$ by $f(1)=0$. On $\SquaredWallDistance>3d/2$, we have
$\|f/\SquaredWallDistance\|_{*,r>1/2}\lesssim1$ by Hardy's inequality. Therefore, the function
$W_0=\chi f/[i\tau(\lambda-r^2)]$ satisfies
$\|W_0\|_*+\delta\|D_k W_0\|_*\lesssim\sqrt{d/\delta}$, where the region
$\SquaredWallDistance<d/2$ is estimated by the same pointwise bound, and on the inner disk, the denominator is
bounded below and $f/r\in L^2_*$. Let $\psi_0=T_D^{-1}W_0$ and
$U_0=\mathcal H\psi_0$. Then $\psi_0(1)=W_0(1)=0$, where the second equality follows from
$f(1)=0$. By the elliptic estimate of Lemma~\ref{rw07:bridge} with the radial variable $r$,
the endpoint $B=1$, the axial frequency $J=L$ and the exponent
$s=0$, which holds for $n\ge1$, we have
\[
 \|D_k(U_0-W_0)\|_*\lesssim\|W_0/r\|_*\le\|kW_0\|_*,
 \qquad \|D_k U_0\|_*\lesssim\|D_k W_0\|_* .
\]
For $v\in E$,
integrating by parts in $r\,dr$, we get
\[
 \langle TU_0,v\rangle_*
 =-\int_0^1\left[U_0'\bar v'+k^2U_0\bar v
       +\frac{2L^2r}{\kappa^2}U_0'\bar v\right]r\,dr .
\]
Here the wall term vanishes by $v(1)=0$, and the axis term vanishes
for smooth regular modes. Since $\chi/(\lambda-r^2)$ is smooth for fixed parameters, by approximation of $f$ and $v$ by smooth
functions in $E$, the bounds and the identity hold for general
$f,v\in E$.
By $2L^2r/\kappa^2\le2k$, we obtain
$\|TU_0\|_{E^*}\lesssim\|D_k W_0\|_*$. In the notation of
\eqref{engvp:basic}, we also have $TU_0=j_1'+j_2$ with
$j_1=U_0'$ and $j_2=c_T U_0'-k^2U_0$, where
$c_T=r^{-1}-2L^2r/\kappa^2$ satisfies $|c_T|\le k$. Therefore,
$\|(j_1,j_2/k)\|_*\lesssim\|D_k W_0\|_*$.

\emph{Step 2. The remainder.} We have $L^{-1}P_0(\phi-\psi_0)=(1-\chi)f+\delta^3TU_0$.
On $|y|<\delta/4$, $|f|\lesssim\sqrt d$,
so that $\|(1-\chi)f\|_*\lesssim\sqrt{d\delta}$. By
\eqref{engvp:basic} with $s=0$, we get
\begin{align*}
 \|W-W_0\|_*+\delta\|D_k(U-U_0,W-W_0)\|_*
 &\lesssim\delta\|D_k W_0\|_*+\delta^{-1}\|(1-\chi)f\|_*\\
 &\lesssim\sqrt{d/\delta}.
\end{align*}
Adding the bounds for $W_0$ and $U_0$, we have
$\|W\|_*+\delta\|D_k(U,W)\|_*\lesssim\sqrt{d/\delta}$.

\emph{Step 3. The difference of the vorticities.} We take the inner product of the difference of the two vorticities
with $v\in E$, $\|v\|_E=1$, in $dm=r\,dr/\kappa^2$. On $|y|<\delta/4$, we have $|v|\lesssim\sqrt d$. On the complement, we use
$g=\chi v/\overline{i\tau(\lambda-r^2)}$. By
$|v|\lesssim\sqrt{d+|y|}$ near the critical circle and the lower bound for $|\lambda-r^2|$ on the inner
disk, we have $\|g\|_E\lesssim\delta^{-1}+\sqrt d\,\delta^{-3/2}$.
Therefore,
\begin{align*}
 |\langle (1-\chi)W,v\rangle_m|
 &\lesssim \sqrt{\delta d}\,\sqrt{d/\delta}=d,\\
 \delta^3|\langle TU,g\rangle_m|
 &\lesssim \delta^{3/2}\sqrt d\,
             (\delta^{-1}+\sqrt d\,\delta^{-3/2})\lesssim d.
\end{align*}
It remains to compare the two denominators. Let $b=\Im\lambda$,
$t=\SquaredWallDistance-d$ and $J(t)=f(r)\bar v(r)/(2\kappa^2)$, where $dm=|d\SquaredWallDistance|/(2\kappa^2)$. On $|t|<d/2$, by $f(1)=v(1)=0$ and the fundamental
theorem of calculus, we have
\[
 |J(0)|\lesssim_P d,\qquad
 |J(t)-J(0)|\lesssim_P\sqrt{d|t|}.
\]
Since $\chi$ is even, the integral of the odd part of $\chi(t+ib)^{-1}$ vanishes. Therefore,
\begin{align*}
 \left|\int_{-d/2}^{d/2}\frac{\chi J}{t+ib}\,dt\right|
 &\le \pi |J(0)|+
 C_P\sqrt d\int_{-d/2}^{d/2}|t|^{-1/2}\,dt\lesssim_P d,\\
 \int_{-d/2}^{d/2}\frac{|J(t)|}{d+t}\,dt&\lesssim_P d ,
\end{align*}
where the term with $J(0)$ vanishes for $b=0$. For $\SquaredWallDistance<d/2$, we have
$|f v|\lesssim_P \SquaredWallDistance$, and the two integrals are bounded by
$C_P\int_0^{d/2}(1+\SquaredWallDistance/d)\,d\SquaredWallDistance\lesssim_Pd$. For $\SquaredWallDistance>3d/2$, by $|b|\le d$, we have
\[
 \left|\frac1{\SquaredWallDistance-d+ib}-\frac1\SquaredWallDistance\right|\le\frac{C d}{{\SquaredWallDistance}^2},
 \qquad \int_0^1\frac{|fv|}{{\SquaredWallDistance}^2}\,dm
 \le\|f/\SquaredWallDistance\|_{L^2(dm)}\|v/\SquaredWallDistance\|_{L^2(dm)}\lesssim_P1 .
\]
Here the last inequality follows from Hardy's inequality at the wall on $r>1/2$ and $\SquaredWallDistance\ge3/4$ on
$r\le1/2$. By the duality for the Dirichlet elliptic problem, we obtain \eqref{engvp:enddiff}.
\end{proof}

\begin{lemma}[Strong sources for the full curvature operator]\label{rw12:strong}
There exist $P_s$ and $c_0(s,\ell_0)>0$ such that the auxiliary inverse
of $\mathcal P$ exists and satisfies
\[
 A(\|D_k\phi\|_*+q\|\phi\|_s)
     +\nu(\|D_k(U,W)\|_s+\delta^{-1}\|W\|_s)
 \lesssim \min(R_0(F),R_1(F)),\qquad \mathcal P\phi=F .
\]
\end{lemma}

\begin{proof}
\emph{Step 1. Large $p$.} We treat $ilc\phi$ as a source in Lemma~\ref{rw12:strong0}.
By $|c|\le4$, $|c'|\lesssim k$ and
$\kappa\ge\max(1,pr)$, we have
\[
 R_1(ilc\phi)\le C_s A\sup_r(r^s/\kappa)\,\mathcal E(\phi)
                \le C_s p^{-s}\mathcal N(\phi;U).
\]
We choose $P_s$ so that the product of $C_s$ and the constant in Lemma~\ref{rw12:strong0} is at most $P_s^s/2$. For $p\ge P_s$, the curvature term is then at most half of $\mathcal N(\phi;U)$, and the estimate follows.

\emph{Step 2. The limiting operator for bounded $p$.} For $p<P_s$, we apply Lemma~\ref{rw12:endpoint}
with $P=P_s$. We claim that the operator $I+T_D^{-1}(c\,\cdot/\SquaredWallDistance)$ is invertible on both $E$ and
$L^2_s$. By Hardy's inequality at the wall for the function paired with it, the multiplication by $c/\SquaredWallDistance$ maps $L^2_s$ into $E^*$. For functions in the unit ball of $E$, the squared $L_s^2$ norm on $r<t$ is $O(t^{2-2s})$. By Rellich's theorem on $r>t$, the embedding $E\hookrightarrow L_s^2$ is compact. For the injectivity, we use
$(-T-c/\SquaredWallDistance)\SquaredWallDistance=k^2\SquaredWallDistance$. With $dm=r\,dr/\kappa^2$, for a compactly supported function $u$, we have
\[
 \big\langle(-T-c/\SquaredWallDistance)u,u\big\rangle_m
   =\int {\SquaredWallDistance}^2|(u/\SquaredWallDistance)'|^2\,dm+\int k^2|u|^2\,dm .
\]
By density in $E$, the lower bound holds for all $u\in E$. For bounded $L$, the bounds for the inverse are uniform. Indeed, at a fixed angular
frequency, the energy norms are uniformly equivalent, the elliptic forms depend
continuously on $L$ in the form norm, and by Hardy's inequality, $(c(L)-c(L'))/\SquaredWallDistance$ maps $L^2_s$ into $E^*$
with norm at most $C|L-L'|$. The claim follows from the continuity
of the inverse and the compactness of the interval of frequencies.

\emph{Step 3. Bounded $p$.} Let $\phi_F=P_0^{-1}F$ and $K_e=I+T_D^{-1}(c\,\cdot/\SquaredWallDistance)$. Then
\[
 K_e\phi=\phi_F-(\mathscr S-\mathscr S_e)(i\tau c\phi).
\]
We estimate the right-hand side first in $E$ and then in $L_s^2$. By $E\hookrightarrow
L^2_s$ and Lemma~\ref{rw12:endpoint}, we have
\begin{align*}
 \|\phi\|_E&\le C\|\phi_F\|_E+C_{P_s}d\|\phi\|_E,\\
 q\|\phi\|_s&\le Cq\|\phi_F\|_s+C_{P_s}qd\|\phi\|_E.
\end{align*}
We take $c_0$ small enough so that $C_{P_s}c_0\le1/2$ and use $qd=1+pd\le1+P_sc_0$.
Applying Lemma~\ref{rw12:strong0} to $F$ and then to the
curvature term $ilc\phi$, we obtain the bounds for $\phi$ and for the derivatives of $U$ and $W$.

\emph{Step 4. Existence.} At fixed mode and viscosity, use the mixed realization of $T\mathcal H_n$ in Appendix~\ref{seriesI:fredholm}, with $\phi(1)=(T\phi)(1)=0$.
The term $il(\lambda-r^2)T\phi$ is compact into the dual of the Dirichlet energy space. The operator without curvature thus has index zero. Its kernel consists of regular solutions and is trivial by the preceding estimates. The curvature term is also compact in this realization. Therefore, Steps~1 and~3
also give the inverse of $\mathcal P$ for $p\ge P_s$ and $p<P_s$. The scalar equation is treated by
the same argument with the second-order form of $-T$. The closure in the energy norm selects the solution regular at the axis. For the $R_0$ estimate use density in $L_s^2$ at fixed mode.
For $R_1$ we approximate by smooth functions up to the wall, allowing a
nonzero trace. Indeed, take $\xi_t=0$ on $r<t$ and $\xi_t=1$ on $r>2t$,
with $|\xi_t'|\lesssim t^{-1}$. Since $1/r\le k$, we have
\[
 N((1-\xi_t)F)\lesssim
 \|\mathbf 1_{r<2t}\kappa^{-1}(\partial_r,\widetilde q)F\|_*
 \longrightarrow0 .
\]
On $[t,1]$ ordinary $H^1$ approximation applies.
\end{proof}

\subsection{Mixed divergence data and inversion across the critical circle}

\begin{lemma}[Weighted vorticity near the wall and the critical circle]\label{rw12:mixed}
Let $(-\nu T+V)W=j_1'+j_2$ with $W(1)=0$, and let $R=B(j_1,j_2/k)$. Then
\begin{equation}
 \nu\{B(W')+\|\widetilde q W\|_s\}\lesssim R .\label{engvp:mixed}
\end{equation}
\end{lemma}

\begin{proof}
\emph{Step 1. Outside the critical ring.} Since $m,\rho\ge c a_0$, we have
$\|(j_1,j_2/k)\|_s\lesssim R/a_0$. If $a\ge1$, by $q\le p+\delta^{-1}$
and $k\ge p$, \eqref{engvp:mixed} follows from \eqref{engvp:basic}. Let $a<1$. Multiplying the
bound for $\|W\|_s$ in \eqref{engvp:basic} by $q\delta=a$, we get
$\nu q\|W\|_s\lesssim R$. We replace $\rho$
by the equivalent weight $\min(1,b+\eta q(1-r)/b)$ with a small fixed $\eta$, and let
$D_1=(1-\theta)\rho$. On each side of $y=0$, we take the inner product with
$(1\pm i\epsilon_s)D_1^2W$, where the sign is chosen such that the potential term is positive. Taking the real part, we have
\begin{align*}
 c\nu\|D_1 D_k W\|_s^2+cLd\|D_1W\|_s^2
 &\le C\nu\|D_1'W\|_s^2
    +CR(\|D_1 D_k W\|_s+\|D_1'W\|_s),\\
 \nu\|D_1'W\|_s^2
 &\le C\eta^2Ld\|D_1W\|_s^2+CR^2/\nu .
\end{align*}
Here we used $\nu|\rho'/\rho|^2\le\eta^2\nu q^2/b^4\le\eta^2Ld$ and, for the derivative of
$\theta$,
$\nu d^{-2}\|W\|_s^2\lesssim R^2/\nu$. The bound for the source follows by integrating $j_1'$ by parts. Taking $\eta$ small enough so that $C\eta^2<c/4$ and using Young's inequality,
we obtain $\nu\|D_1D_k W\|_s\lesssim R$, which contains the bound for $kW$ on a
fixed inner disk. On its complement, $k\lesssim p$.

\emph{Step 2. The frozen operator.} In the critical ring, let $v=\theta W$, and replace $4r^2$
by $4\Re\lambda$ in the principal part. For $\mathcal A=-4\nu\Re\lambda\,\partial_y^2-il y-l\Im\lambda$,
we have
\[
 \nu\|M v_y\|+\nu\delta^{-1}\|Mv\|
 \lesssim\|MB_1\|+\delta\|MB_0\|,\qquad \mathcal A v=\partial_y B_1+B_0 .
\]
Indeed, by reflection, we may assume $l>0$. In the variables
$z=\delta\eta$ and $t=\delta\xi$, the absolute value of the rescaled kernel is bounded by
$C{\bf1}_{t\le z}\exp(-c\int_t^z u^2du)$. After multiplication by
$(1+|z|)(1+|t|)$, both Schur bounds still hold, by
$e^{-c z^2(z-t)}$ near $z$ and $\int_t^z u^2du\ge(z-t)^3/12$
elsewhere. The spectral shift is $O(\epsilon\sqrt\delta)$ after rescaling, and
$m(z/\delta)\le m(t/\delta)$ on the support of the kernel.

\emph{Step 3. The errors.} Multiplication by a smooth cutoff at the scale $d$ is bounded in the norm $\|M\cdot\|_2$, since $m(\eta)/m(\xi)\le C(1+|\eta-\xi|/q)$
and $qd\ge1$. By $4\nu yv_{yy}=\partial_y(4\nu yv_y)-4\nu v_y$, the replacement of the principal coefficient
contributes at most $C(d+\delta)\nu\|Mv_y\|$, and the first-order
drift contributes at most $C\delta\nu\|Mv_y\|$. Since $\delta\le d\le c_0$, taking $c_0$ small enough so that
$3Cc_0\le1/2$, we bound both by half of the left-hand side. For $\theta j_1'=(\theta j_1)'-\theta'j_1$, the first term contributes at most $CR$ to $\|MB_1\|$, and the second at most $C\delta R/(d a_0)$ to $\delta\|MB_0\|$. We also have $\delta\|M\theta j_2\|\lesssim\delta p R$.
Writing $\theta'W'=(\theta'W)'-\theta''W$, we bound the terms with derivatives of the cutoff by $C\nu(d^{-1}+\delta d^{-2})\|W\|_s$. The term of order zero omitted in $\mathcal A$ is bounded by $C\nu\delta p^2\|W\|_s$. All these terms are $O(R)$, where we use $\rho\asymp1$ on $\operatorname{supp}\theta'$, and
\eqref{engvp:mixed} follows.
\end{proof}

\begin{lemma}[Viscous correction at the axis]\label{rw12:axis}
Let $\phi=T_D^{-1}W$. Then
\[
 \|D_k(\mathcal H-T)\phi\|_s\lesssim_s\|W/r\|_s .
\]
In particular, $\nu\|D_k(\mathcal H-T)\phi\|_s\lesssim R$ for the solution
of Lemma~\ref{rw12:mixed}.
\end{lemma}

\begin{proof}
\emph{Step 1. The first-order equation.} Let $E_1=(\mathcal H-T)\phi$, $a_n=2n^2/(r\kappa^2)$ and
$P=(n+2)/r+L^2r/n$. Subtracting the two operators, we get
$E_1=-a_n\phi'+2n\phi/r^2$. With $c_T=1/r-2L^2r/\kappa^2$, we have
$\phi''=W-c_T\phi'+k^2\phi$ and
\[
 a_n c_T-a_n'+2n/r^2-Pa_n=0,\qquad
 -a_n k^2-4n/r^3+2nP/r^2=2L^2/r .
\]
Therefore, $E_1'+P E_1=-a_n W+2L^2\phi/r$. Let $w=r^{1-2s}$. Integrating the cross term by parts, we have
\begin{align*}
 \|E_1'+P E_1\|_s^2
  &=\|E_1'\|_s^2+\int_0^1\!\left(P^2-P'-(1-2s)P/r\right)|E_1|^2w\,dr
     +[wP|E_1|^2]_0^1,\\
 P^2-P'-(1-2s)P/r
  &=\frac{(n+2)(n+2+2s)}{r^2}
     +\frac{2(n+1+s)}nL^2+\frac{L^4r^2}{n^2}\ge k^2.
\end{align*}
For smooth regular modes, $E_1=O(r^n)$ at the axis, since the leading terms of order
$r^{n-2}$ cancel. Therefore, the boundary term is
$P(1)|E_1(1)|^2\ge0$. By approximation and $a_n\le2/r$, we obtain
\[
\|D_k E_1\|_s\le 2\|W/r\|_s+2L^2\|\phi/r\|_s .
\]

\emph{Step 2. The bound for $\phi/r$.} It remains to prove that $L^2\|\phi/r\|_s\lesssim_s\|W/r\|_s$.
For $n\ge2$, this follows from the Dirichlet
energy with the exponent $s+1$, since $(1+s)/n<1$. For $n=1$, let $z=Lr$, $g(z)=\phi(z/L)/(z/L)$ and
$w(z)=z^3/(1+z^2)$. Then
\begin{align*}
 \mathcal Lg&=-w^{-1}(w g')'
              +\left(1+\frac{2}{1+z^2}\right)g
              =-\frac{W(z/L)}{L^2(z/L)},\qquad g(L)=0.
\end{align*}
Let $a$ be the regular solution of $\mathcal La=0$ with $a(0)=1$.
Integrating $(w a')'=w(1+2/(1+z^2))a$ from $0$, we get $a\ge1$ and
$a'\ge0$, and on $(0,1)$, we also get $a'/a\lesssim z$,
so that $a\lesssim1$ there. A second solution, which vanishes at $L$, is
$a(z)\int_z^L[w(u)a(u)^2]^{-1}\,du$. Its weighted Wronskian with
$a$ is $-1$, and therefore the inverse with respect to the Lebesgue measure has the kernel
\[
 G_L(z,t)=w(t)a(z)a(t)\int_{\max(z,t)}^L
                  \frac{du}{w(u)a(u)^2}.
\]
To bound this integral uniformly in $L$, we extend
$a$ to $(0,\infty)$. For $z\ge1$, we have $0<w'/w\le3$, and therefore
$a''+3a'-a\ge0$. The solution of $y''+3y'-y=0$
with $y(0)=1$ and $y'(0)=0$ satisfies $y(h)\ge c e^{\mu h}$ for $h\ge0$
with $\mu=(\sqrt{13}-3)/2$. Since the forward kernel of this
equation is positive, we get $a(z+h)\ge c e^{\mu h}a(z)$.
Therefore, with $m=\max(z,t)$, we have
\[
 \int_m^\infty\frac{du}{w(u)a(u)^2}\lesssim
 \begin{cases}
 m^{-2},&m\le1,\\[2pt]
 [w(m)a(m)^2]^{-1},&m\ge1 .
 \end{cases}
\]
For $z,t\le1$, this gives $G_L\lesssim t^3/m^2\le t$.
For $m\ge1$, we use $w(t)\le w(m)$ and the exponential bound for the ratio of the values of $a$, and for $t<1\le z$, we also use $w(t)\le t^3$.
Therefore, $0\le G_L(z,t)\lesssim\min(t,1)e^{-c|z-t|}$. On $(0,1)^2$,
the integral of the kernel against $f$ is bounded by
\[
 \int_0^1 t|f(t)|\,dt
 \le\left(\int_0^1 t^{1+2s}dt\right)^{1/2}
     \|f\|_{L^2(t^{1-2s}dt)},\qquad
 \int_0^1 z^{1-2s}dz<\infty .
\]
On $z,t\ge1$, the conjugation by $z^{(1-2s)/2}$ gives at most a
polynomial in $|z-t|$, which is bounded by the exponential. On the two remaining
rectangles, we use the same integral in the small variable and the exponential
decay in the large one. Therefore, the inverse is bounded on
$L^2((0,L),z^{1-2s}dz)$ uniformly in $L$. After rescaling, we obtain
$L^2\|\phi/r\|_s\lesssim_s\|W/r\|_s$ for $n=1$. This completes the proof of the lemma.
\end{proof}

\begin{lemma}[Elliptic response outside the critical circle]\label{rw12:exterior}
Under the assumptions of Lemma~\ref{rw12:mixed}, we have
$A\mathcal E(T_D^{-1}[(1-\theta)W])\lesssim R$.
If $p\delta\ge1$, we also have $A\mathcal E(T_D^{-1}W)\lesssim R$.
\end{lemma}

\begin{proof}
If $p\delta\ge1$, by \eqref{engvp:mixed} and the elliptic estimate, we have
$A\mathcal E(T_D^{-1}W)\lesssim R$. Let $p\delta<1$, so that $a\le2$.
We take the inner product of $(1-\theta)W$ with a function $g$ of either family in the proof of Lemma~\ref{rw12:dual}. Taking the inner product of the scalar equation with
$(1-\theta)g/\bar V$, we see that it is bounded by
$CR/L$ times
\[
 \left\|\frac{D_k g}{\rho(d+\SquaredWallDistance)}\right\|_s+
 \left\|\frac{g}{\rho(d+\SquaredWallDistance)^2}\right\|_s+
 \frac{\|g\|_{2,\,\operatorname{supp}\theta'}}{d^2 a_0} .
\]
For the first family, by Hardy's inequality at the wall, the first two terms are bounded by
$C/(bd)$, and the last by $C/(da_0)$. After multiplication by
$A/L=\delta^{3/2}\sqrt p$, for $a<1$, we use
\[
 \frac{\delta^{3/2}\sqrt p}{bd}\le(\delta/d)^{3/4},\qquad
 \frac{\delta^{3/2}\sqrt p}{da}
       =\frac{\sqrt{p\delta}}{qd}\le1 .
\]
For $1\le a\le2$, we have $b=a_0=1$ and $\delta\le d$.

For the second family with $pd<1$, by \eqref{engvp:tests}, the first two terms on the outer annulus are bounded by
$Cq/\sqrt{pd}$ and the last by $Cq/(\sqrt{pd}\,a_0)$, where we used
$\int_0^{1/2}\rho^{-2}(d+\SquaredWallDistance)^{-2}d\SquaredWallDistance\lesssim d^{-1}+(qd^2)^{-1}$.
The contribution of the inner disk is bounded by $Cq/p$. Since
$1\le qd<2$, $\delta\le d$ and $a_0^{-1}\le1+1/(q\delta)$, we have
\[
 \delta^{3/2}\sqrt p\left(\frac{q}{\sqrt{pd}\,a_0}+\frac qp\right)
 \le 2(\delta/d)^{3/2}+(\delta/d)^{1/2}
       +2(\delta/d)\sqrt{\delta/p}\lesssim1.
\]
Therefore, $A\mathcal E(T_D^{-1}[(1-\theta)W])\lesssim R$.
\end{proof}

\begin{lemma}[Localized double primitive of the critical vorticity]\label{rw12:primitive}
Let $W$ and $R$ be as in Lemma~\ref{rw12:mixed}, and let $p\delta\le1$.
Let $v=\theta W/(4r^2)$, and let $S_\sigma$
denote the convolution with a smooth, even kernel of unit mass supported
in $[-\sigma/8,\sigma/8]$, where $\sigma=\sqrt{\delta/q}\le d$.
Then
\begin{equation}
 L\delta^{3/2}\|S_\sigma v\|_1+
 Lq\delta\|\partial_y^{-2}(1-S_\sigma)v\|_2\lesssim R .\label{engvp:primitive}
\end{equation}
The double primitive taken from the left is supported in $|y|\le(1/3+1/8)d$.
\end{lemma}

\begin{proof}
\emph{Step 1. The Fourier equation.} We extend $v=\theta W/(4r^2)$ by zero in $y$.
As in the proof of Lemma~\ref{rw12:mixed}, it satisfies $\mathcal Av=\partial_y B_1+B_0$ with
$\|MB_1\|+\delta\|B_0\|\lesssim R$, where the norm of $B_0$ has no multiplier.
Indeed, the drift terms without an additional derivative
are $O(\nu\|v_y\|)\lesssim R/a_0$ by \eqref{engvp:mixed}, and
$\delta/a_0$, $\delta p/a_0$ and $\delta/(da_0)$ are bounded. The
factor $1/(4r^2)$ has bounded derivatives on the annulus.

Since $p\delta\le1$ and $\delta\le d$, we have $0<a=q\delta=p\delta+\delta/d\le2$.
For $l<0$, complex conjugation sends $(l,\lambda)$ to $(-l,\bar\lambda)$
and $\widehat f(\eta)$ to $\overline{\widehat f(-\eta)}$, preserving
the one-sided norm with the new sign. We may thus take $l=L$.
Let $z=\delta\eta$, $u=L\delta^{3/2}\widehat v(z/\delta)$,
$g_1=\delta^{-1/2}\widehat B_1(z/\delta)$,
$g_0=\delta^{1/2}\widehat B_0(z/\delta)$ and $m_a=m(\cdot/\delta)$. Then
\[
 u'+(4\Re\lambda\,z^2+c_1)u=izg_1+g_0,\qquad
 c_1=-\Im\lambda/\delta,\qquad \|m_a g_1\|_2+\|g_0\|_2\lesssim R .
\]
Indeed $\widehat{-iLyv}=L\partial_\eta\widehat v$ and
$|c_1|\le\epsilon\sqrt\delta$.
Let $K(z,t)$ be the kernel in the proof of Lemma~\ref{rw12:mixed}.
It vanishes for $t>z$, and the $L_t^2$ norms of $K(z,\cdot)$ and $tK(z,\cdot)$
are bounded by the exponential estimate.
For $z\le0$, $m_a(t)=1$ on the support of the kernel. For $0<z<1$, the additional
contribution of $0<t<z$ in the integral of $g_1$ is bounded by
\[
 C\|m_a g_1\|_2
 \left(\int_0^z t^2(1+t/a)^2\,dt\right)^{1/2}
 \lesssim R(z^{3/2}+z^{5/2}/a).
\]
For $z\ge1$, we use $m_a^{-1}\le1+a^{-1}$ in the same integral.
Therefore,
\[
 |u(z)|\lesssim R
 \begin{cases}
  1,&z\le0,\\
  1+z^{5/2}/a,&0<z<1,\\
  1+a^{-1},&z\ge1 .
 \end{cases}
\]

\emph{Step 2. The two estimates.} Let $J$ be the smoothing kernel at the unit scale, so that $\widehat J(0)=1$,
and let $G(z)=\widehat J(z/\sqrt a)u(z)$. Differentiating $G$,
using the equation for $u'$,
$|z\widehat J(z/\sqrt a)|/m_a(z)\lesssim1$, the pointwise bound for $u$
and the rapid decay of $\widehat J$, we get
\[
 \|G\|_2\lesssim a^{1/4}R,\qquad
 \|G'\|_2\lesssim a^{-1/4}R,\qquad
 \|\check G\|_1\lesssim\|G\|_2^{1/2}\|G'\|_2^{1/2}\lesssim R .
\]
For the second estimate, let $h(z)=a(1-\widehat J(z/\sqrt a))/z^2$.
Since $J$ is even with unit mass, we have $|h(z)|\lesssim\min(1,a/z^2)$, and therefore
\[
 |h(z)u(z)|\lesssim R
 \begin{cases}1+|z|^{1/2},&|z|\le1,\\ |z|^{-2},&|z|>1,\end{cases}
 \qquad \|hu\|_2\lesssim R .
\]
By $\sigma\eta=z/\sqrt a$, $d\eta=dz/\delta$,
$\widehat v(\eta)=u(z)/(L\delta^{3/2})$ and Plancherel's theorem, we obtain
\begin{align*}
 L\delta^{3/2}\|S_\sigma v\|_1
   &=\|\check G\|_1\lesssim R,\\
 Lq\delta\|\partial_y^{-2}(1-S_\sigma)v\|_2
   &=(2\pi)^{-1/2}\|h u\|_{L^2_z}\lesssim R .
\end{align*}

\emph{Step 3. The support.} For $f=(1-S_\sigma)v$, we have
\[
 \int f=0,\qquad \int y f(y)\,dy
  =-\left(\int yJ_\sigma(y)\,dy\right)\int v=0 .
\]
Therefore, for $y$ to the right of the support of $f$, its double primitive from the left is
\[
\int_{-\infty}^y(y-t)f(t)\,dt=y\int f-\int t f(t)\,dt=0 ,
\]
which proves the claim on the support.
\end{proof}

\begin{lemma}[Decomposition of the displacement]\label{rw12:split}
Under the assumptions of Lemma~\ref{rw12:mixed}, we have $T_D^{-1}W=\phi_1+\phi_2$
with $\phi_j(1)=0$, $\operatorname{supp}\phi_2\subset[1/2,1]$ and
\[
 A\mathcal E(\phi_1)+Lq\delta\|\phi_2\|_s\lesssim R .
\]
\end{lemma}

\begin{proof}
For $p\delta\ge1$, we take $\phi_2=0$ and use Lemma~\ref{rw12:exterior}.
Let $p\delta<1$. By the same lemma, it suffices to consider $T_D^{-1}(\theta W)$. Let $v$ be the function of Lemma~\ref{rw12:primitive}.

Let $v_2=\partial_y^{-2}(1-S_\sigma)v$, where the primitive is taken from the
left. By Lemma~\ref{rw12:primitive}, $v_2$ is supported in $|y|\le(1/3+1/8)d$.
Let $\phi_2(r)=v_2(y)$. On the critical ring, we have
\[
 T v_2=4r^2\partial_y^2v_2+\frac{4n^2}{\kappa^2}\partial_yv_2-k^2v_2,
 \qquad \partial_y^2v_2=v-S_\sigma v .
\]
Therefore,
\[
T\big(T_D^{-1}(\theta W)-v_2\big)=
4r^2S_\sigma v-4n^2\kappa^{-2}\partial_yv_2+k^2v_2 .
\]
On this ring, $r\asymp1$, $k\asymp p$, and the drift coefficient and its
first derivative are uniformly bounded. For $g$ in either family in the proof of
Lemma~\ref{rw12:dual}, integrating by parts in $y$, where $v_2$ vanishes at the endpoints, we get
\begin{align*}
 \left|\left\langle -4n^2\kappa^{-2}\partial_y v_2+k^2v_2,g\right\rangle_s\right|
 &\lesssim \|v_2\|_2\big(\|g'\|_s+(1+p^2)\|g\|_s\big)
 \lesssim q\|v_2\|_2 .
\end{align*}
Here, for the first family, we used $\|g'\|_s+p\|g\|_s\lesssim1$, and for the second,
$\|g'\|_s+p\|g\|_s\lesssim q/p$.
If the source of $T_D^{-1}$ is a unit point mass at
$t$ in this ring, by the bounds for the two families, the energy norm and the $L^2_s$ norm of the solution are $O(p^{-1/2})$ and
$O(p^{-1/2}\min(1-t,p^{-1}))$, respectively.
Since $1-t\asymp d$, the norm $\mathcal E$ of the solution with the source $4r^2S_\sigma v$ is
$O(p^{-1/2}\|S_\sigma v\|_1)$. By
$A/(L\delta)=\sqrt{p\delta}\le1$ and \eqref{engvp:primitive}, we obtain
$A\mathcal E(\phi-\phi_2)+Lq\delta\|\phi_2\|_s\lesssim R$.
The support of $\phi_2$ lies strictly inside the pipe and in $[1/2,1]$.
\end{proof}

\subsection{The forced wall slope}

\begin{lemma}[Poisson representation for the wall slope]\label{rw12:poisson}
Let $b_T$ be the solution of $Tb_T=0$ with $b_T(1)=1$ which is regular at the axis, and let
$K=p^2b_T/\kappa^2$. For $\phi=T_D^{-1}W$, we have
\[
 \phi'(1)=\int_0^1 WKr\,dr,\qquad
 \nu p^{3/2}|\phi'(1)|\lesssim \nu p\|W\|_s .
\]
Moreover, the kernel satisfies
\begin{equation}
 \|r^sK\|_*+p^{-1}\|r^s D_k K\|_*\lesssim p^{-1/2},\qquad
 |\partial_r^j K|\lesssim_j p^j e^{-c p(1-r)}\quad(r>1/2).
 \label{engvp:pois}
\end{equation}
\end{lemma}

\begin{proof}
\emph{Step 1. The formula.} By Green's identity with $dm=r\,dr/\kappa^2$, we have
\[
 \int (T\phi)\bar b_T\,dm
 =\left[\frac{r}{\kappa^2}(\phi'\bar b_T-\phi\bar b_T')\right]_0^1
 =p^{-2}\phi'(1).
\]
Therefore, the first formula holds. Let $I(r)=I_n(Lr)$, where $I_n$ is the modified
Bessel function of the first kind, and let $I'$ denote the derivative in $r$. By the
Bessel equation $(rI')'=rk^2 I$, we have
\[
 b_T=\frac{r I'}{I'(1)},\qquad
 \frac r{\kappa^2}b_T'=\frac{I}{I'(1)},\qquad
 Tb_T=\frac{\kappa^2}{r}\frac{I'}{I'(1)}-k^2\frac{rI'}{I'(1)}=0 .
\]

\emph{Step 2. The decay of $b_T$.} By the power series of $I_n$, $b_T>0$ for $r>0$, and $b_T$ is regular at $0$. Let $z=b_T'/b_T$,
$\vartheta=L^2r^2/\kappa^2$ and $c_T=(1-2\vartheta)/r$. Then
\[
 z'=F(r,z):=k^2-c_Tz-z^2,\qquad
 k'=-(1-\vartheta)k/r .
\]
We compare $z$ with $k$ and $2k$, for which
\[
 F(r,k)-k'=\vartheta k/r\ge0,\qquad
 F(r,2k)-2k'=-3k^2+2\vartheta k/r\le-k^2 .
\]
By the series of $I_n$,
$z-k=L^2r/[2n(n+1)]+O(r^3)$ at zero for each fixed mode. By comparison for this scalar
equation, $k\le z\le2k$. Integrating $z\ge p$ from $1$ to $1/2$ and
then $z\ge n/r$, we get
\[
 0<b_T(r)\le
 \begin{cases}
 e^{-p(1-r)},&1/2\le r\le1,\\
 e^{-p/2}(2r)^n,&0<r\le1/2 .
 \end{cases}
\]

\emph{Step 3. The bounds for $K$.} On $r>1/2$, we have $b_T''=-c_T b_T'+k^2b_T$ and $|b_T'|\le2k b_T$.
Differentiating successively, we get $|\partial_r^jK|\lesssim_j
p^j e^{-p(1-r)}$. For $r<1/2$, we use $|K'|\le(2k+2/r)K$,
$K\le(p/n)^2e^{-p/2}(2r)^n$ and
\[
\int_0^{1/2}(2r)^{2n}r^{2s-1}\,dr=\frac{2^{-2s}}{2n+2s} .
\]
On this interval, all polynomial factors in $p$ are bounded by means of
the exponential. On the outer interval, $\int_{1/2}^1e^{-2p(1-r)}dr\le(2p)^{-1}$.
This proves \eqref{engvp:pois}.

By the Cauchy--Schwarz inequality and the first bound in
\eqref{engvp:pois}, we obtain $|\phi'(1)|\lesssim p^{-1/2}\|W\|_s$, which is the second estimate.
\end{proof}

To compare the two terms in $\Gamma$, let
\[
 \gamma=L\delta^{3/2}\left(\frac{1+pd}{1+p\delta}\right)^{3/4}.
\]
Let $u_0=p\delta$, $v_0=pd$ and $S=[(1+v_0)/(1+u_0)]^{3/4}$.
Since $\delta\le d$, we have $h\le\delta$ and $u_0\le v_0$. In particular, we get
\begin{align*}
 \frac{\gamma h^{3/2}}{\nu}
 &=\left(\frac{q\delta}{1+p\delta}\right)^{3/4}\asymp b,
 & H^{-1}&\asymp p+h^{-1},\\
 \nu bH^{-3/2}&\asymp\nu b p^{3/2}+\gamma
                  \asymp\nu p^{3/2}+\gamma .
\end{align*}
For the last relation, if $q\delta<1$, then
$(ph)^{3/2}\le(p\delta)^{3/2}\le b$, so that $\nu p^{3/2}\lesssim\gamma$, and
if $q\delta\ge1$, then $b=1$. In particular, if $ph\ge1$, then
$\Gamma\lesssim\nu p^{3/2}$.

The factor $b$ in $\Gamma$ is needed already for
fixed $0<d<c_0$, $n$, $L$ and $\Im\lambda=0$. We choose a smooth function
$\phi$ supported near the wall with $\phi(1)=0$, $\phi'(1)=1$ and
$\phi''(1)=-c_T(1)$, where $c_T=r^{-1}-2L^2r/\kappa^2$.
Then $T\phi(1)=0$, and the source $F_\nu=\mathcal P\phi$ is supported away from the axis and
bounded in $H^1$ uniformly in $\nu$. We have
\[
 R_0(F_\nu)=O(\nu^{1/3}),\qquad R_1(F_\nu)=O(\nu^{1/2}),\qquad
 H\asymp\nu^{1/2},\quad b\asymp\nu^{1/4}.
\]
Therefore, $\Gamma|\phi'(1)|\asymp\nu^{1/2}$ in the next lemma, while without $b$,
the left-hand side would be of order $\nu^{1/4}$.

\begin{lemma}[Wall slope for strong sources]\label{rw12:strongwall}
For the regular auxiliary solution of $\mathcal P\phi=F$, we have
$\Gamma|\phi'(1)|\lesssim \min(R_0(F),R_1(F))$.
\end{lemma}

\begin{proof}
\emph{Step 1. The part near the axis.} Let $R=\min(R_0(F),R_1(F))$. For $ph\ge1$, the estimate follows from the bound for $\|W\|_s$ in Lemma~\ref{rw12:strong} and Lemma~\ref{rw12:poisson}. Let $ph<1$. In $-\nu TU+VW=F-ilc\phi$, the curvature term satisfies
$R_1(ilc\phi)\lesssim R$ by Lemma~\ref{rw12:strong}. We split the integral $\int_0^1 WKr\,dr$ using a cutoff
$\chi_i$ equal to one for $r<1/3$ and to zero for $r>1/2$. With
$dm=r\,dr/\kappa^2$ and $c_T=r^{-1}-2L^2r/\kappa^2$, integrating by parts
and using $Tb_T=0$, we have
\[
 I_i=p^2\int_0^1 \phi\{2\chi_i'b_T'
                 +(\chi_i''+c_T\chi_i')b_T\}\,dm .
\]
On the support of $\chi_i'$, we have $\kappa\asymp p$ and
$|b_T'|+p|b_T|\lesssim p e^{-cp}$. Therefore,
$|I_i|\lesssim e^{-cp}\|D_k\phi\|_*$, and
$\gamma|I_i|\lesssim R$ by $\gamma/A=S/\sqrt p$.

\emph{Step 2. The two collars.} On the remaining annulus, we remove the wall collar $\SquaredWallDistance<h/4$ and the
critical collar $|y|<\delta/4$ by smooth cutoffs equal to one
on $\SquaredWallDistance<h/8$ and $|y|<\delta/8$, respectively, where the second one is even in $y$.
These collars are disjoint, since $\SquaredWallDistance+y=d$ and $h\le\delta\le d$.
By \eqref{engvp:pois}, $W(1)=0$ and $r\,dr=|d\SquaredWallDistance|/2=dy/2$, the corresponding integrals satisfy
\begin{align*}
 |I_{\rm wall}|&\lesssim \|W'\|_s\int_0^{h/4}\sqrt{\SquaredWallDistance}\,d\SquaredWallDistance
                      \lesssim h^{3/2}\|W'\|_s,\\
 |I_{\rm core}|&\lesssim e^{-cpd}\sqrt\delta\,\|W\|_s .
\end{align*}
Since $\gamma h^{3/2}/\nu\asymp b\le1$ and
$\gamma\delta^{3/2}/\nu=S$, we get
\[
\gamma(|I_{\rm wall}|+|I_{\rm core}|)\lesssim
 (1+S e^{-cpd})R\lesssim R .
\]

\emph{Step 3. The viscous term.} On the complement, let $g$ be $K/\bar V$ times the remaining cutoff.
With the inner product $(\cdot,\cdot)_*$ in $r\,dr$, the corresponding integral is
$(F-ilc\phi,g)_*+\nu(TU,g)_*$. Since $g$ vanishes near both endpoints, we have
\[
 (TU,g)_*=-\int_0^1\!\left[U'\bar g'+k^2U\bar g+
                 \frac{2L^2r}{\kappa^2}U'\bar g\right]r\,dr .
\]
Therefore, the viscous term is bounded by $\nu\|D_kU\|_s$ and one derivative of $g$.
After multiplication by $\gamma$, the norm of $D_k g$ on the outer annulus is at most
\[
 C\frac\gamma L\left[e^{-cpd}(\delta^{-3/2}+p\delta^{-1/2})
 +\sqrt p/d+(d\sqrt h)^{-1}\right]\lesssim1.
\]
Indeed, on $|y|<d/2$, the kernel and its derivative are bounded by
$Ce^{-cpd}$ and $Cpe^{-cpd}$, respectively, and for $|y|>\delta/8$,
\[
 \left(\int_{|y|>\delta/8}|y|^{-4}\,dy\right)^{1/2}\lesssim\delta^{-3/2},
 \qquad
 \left(\int_{|y|>\delta/8}|y|^{-2}\,dy\right)^{1/2}\lesssim\delta^{-1/2}.
\]
These two integrals bound the terms with the derivative of $1/V$ (and of the cutoff in $y$)
and with the derivative of $K$, respectively. For $|y|\ge d/2$,
by \eqref{engvp:pois}, $\|D_k K\|_{2,\mathrm{out}}\lesssim\sqrt p$.
The derivative of the wall cutoff has the $L^2$ norm $O(h^{-1/2})$, and
the remaining term with the derivative of $1/V$ is at most
$C d^{-3/2}\le C/(d\sqrt h)$. The product with $\gamma/L$ is bounded,
since
\begin{align*}
 S e^{-cpd}(1+p\delta)&\le(1+pd)^{7/4}e^{-cpd}\le C,\\
 \delta^{3/2} S\sqrt p/d&\le\sqrt{ph}\le1,\qquad
 \delta^{3/2}S/(d\sqrt h)\le1 ,
\end{align*}
where we used $S\le(d/\delta)^{3/4}$ in the last line.

\emph{Step 4. The source $F$.} Let $I_F$ denote the integral of $F$ against $\bar g$. By the Cauchy--Schwarz inequality, we have
\[
 \gamma|I_F|\lesssim\frac{\gamma}{L}
  (p e^{-cpd}\delta^{-1/2}+\sqrt p/d)\|F/\kappa\|_s\lesssim R_0(F).
\]
For the bound by $R_1$, we subtract $(FK)(0)$ on $|y|<c/q$, as
in the proof of Lemma~\ref{wd:dualmoment}. By \eqref{engvp:pois}
and $\|F\|_\infty\lesssim pN/\sqrt q$, for $t=|y|<c_1/q$, we have
\[
 |(FK)(y)-(FK)(0)|
 \lesssim e^{-c'pd}pN\left(\sqrt t+\frac{pt}{\sqrt q}\right).
\]
Here we used $|F(y)-F(0)|\le\sqrt t\,\|\partial_yF\|_2$ and
$|K(y)-K(0)|\lesssim pt e^{-c'pd}$. Since $p\le q$, the integral of the difference divided by $t$
is at most $Ce^{-c'pd}pN/\sqrt q$.
The term with $(FK)(0)$ satisfies the same bound after the cancellation of the odd
part.
The same bound holds on $c/q<|y|<d/2$, since $\|1/y\|_2\lesssim\sqrt q$.
On $|y|\ge d/2$, the Cauchy--Schwarz inequality gives the bound $C\sqrt p N/(qd)$. Therefore,
\[
 \gamma|I_F|\lesssim\frac{\gamma}{L}
 \left(e^{-c'pd}\frac{p}{\sqrt q}+\frac{\sqrt p}{qd}\right)N
 \lesssim R_1(F).
\]
In the bound by $R_0$, after division by $\delta q$, the coefficients of $\|F/\kappa\|_s$ are bounded by
\[
 S e^{-cpd}p/q\le C,\qquad
 \frac{\sqrt{p\delta}}{(qd)^{1/4}(1+p\delta)^{3/4}}\le1 .
\]
In the bound by $R_1$, after division by $\delta^{3/2}\sqrt p$, we have
$S e^{-c'pd}\sqrt{p/q}\le C$ and $S/(qd)\le1$.
Together with the bound for $\nu p^{3/2}|\phi'(1)|$ in Lemma~\ref{rw12:poisson}, we obtain
the estimate for $\Gamma|\phi'(1)|$. No condition on the trace of $F$ is needed.
\end{proof}

\begin{lemma}[Wall slope for mixed divergence sources]\label{rw12:mixedwall}
Under the assumptions of Lemma~\ref{rw12:mixed}, the function
$\phi=T_D^{-1}W$ satisfies $\Gamma|\phi'(1)|\lesssim R$.
\end{lemma}

\begin{proof}
For $ph\ge1$, the estimate follows from Lemmas~\ref{rw12:mixed} and~\ref{rw12:poisson}.
Let $ph<1$.

\emph{Step 1. The wall collar and the Fourier bound.} Since
$W(1)=0$ and $\rho\asymp b$ there, the integral of $WK$ over the wall collar $\SquaredWallDistance<ch$ is at most $Ch^{3/2}R/(\nu b)$. In the critical ring, let
$v=\theta W$. In the equation $\mathcal Av=\partial_yB_1+B_0$ from the proof of Lemma~\ref{rw12:mixed}, we have
$\|MB_1\|+\delta\|MB_0\|\lesssim(1+\delta p)R$,
also for $p\delta>1$. Indeed, the drift, the terms with derivatives of the cutoff and the variation of the leading coefficient are bounded by \eqref{engvp:mixed}, and the term of order zero is bounded by $\delta\nu p^2\|W\|_s\lesssim\delta pR$. We claim that, for $l>0$,
\[
 |\widehat v(\eta)|\lesssim
 (1+|\eta|/q)(1+\delta p)R/(L\delta^{3/2}).
\]
Indeed, let $D(\xi,\eta)=\int_\xi^\eta t^2dt$.
Apart from the factor $L^{-1}$, the Fourier kernel is bounded by
$C e^{-c\delta^3 D(\xi,\eta)}$ and supported on $\xi\le\eta$, where the spectral shift is
bounded by means of $D(\xi,\eta)\ge(\eta-\xi)^3/12$. We have
\begin{align*}
 \int_{-\infty}^\eta e^{-c\delta^3 D(\xi,\eta)}\,d\xi&\lesssim\delta^{-1},\\
 \int_{-\infty}^\eta \xi^2e^{-c\delta^3 D(\xi,\eta)}\,d\xi
 &= (c\delta^3)^{-1}
 \int_{-\infty}^\eta \partial_\xi e^{-c\delta^3 D(\xi,\eta)}\,d\xi
 =(c\delta^3)^{-1}.
\end{align*}
By the Cauchy--Schwarz inequality in $\xi$ and $m(\xi)^{-1}\le1+|\eta|/q$ for $\xi\le\eta$, we get
the claim.

\emph{Step 2. The critical part.} Let
$g(y)=\tfrac12 K(r(y))\zeta(y/d)$, where $\zeta=1$ on $[-1/3,1/3]$
and $\zeta=0$ outside $(-1/2,1/2)$. Since $1-r\asymp d$ on its support, by
\eqref{engvp:pois}, we have $\|g^{(j)}\|_1\lesssim_j d q^j e^{-cpd}$ for $0\le j\le3$.
Integrating by parts three times and using $qd\ge1$ and $r\,dr=dy/2$, we get
\begin{align*}
 |\widehat g(\eta)|&\lesssim
 d(1+pd)^3e^{-cpd}(1+d|\eta|)^{-3},\\
 \left|\int_0^1 \theta W K r\,dr\right|
 &\le\int_{\mathbb R}|\widehat v(\eta)\widehat g(-\eta)|\,d\eta
 \lesssim \frac{(1+\delta p)(1+pd)^3e^{-cpd}}{L\delta^{3/2}}R .
\end{align*}
Here we used that the integral of
$d(1+|\eta|/q)(1+d|\eta|)^{-3}$ is uniformly bounded.
Since $\Gamma/(L\delta^{3/2})\lesssim(1+pd)^{3/4}$ for $ph<1$, the
product of $\Gamma$ and this part is bounded by $CR$.

\emph{Step 3. The complement.} We take the inner product of the scalar equation in $r\,dr$ with
$(1-\theta)(1-\chi_h)K/\bar V$, where $1-\chi_h$ removes the wall collar.
The terms in which $1-\theta$ multiplies $j_i$, $W'$ or $kW$ are bounded by
\[
 \frac{CR}{L b}\left(\frac{\sqrt p}{d}+d^{-3/2}+\frac1{d\sqrt h}\right)
 \lesssim\frac{R}{L b d\sqrt h}.
\]
Here we used \eqref{engvp:pois}, $|V|\gtrsim L(d+\SquaredWallDistance)$ outside the critical ring
and $1/r\le k$. For the terms with the derivative of $\theta$, we write $1=\theta+(1-\theta)$ on $\operatorname{supp}\theta'$. The norms without weights are at most $CR/a_0$, so that these terms are bounded by $C e^{-cpd}R/(Ld^{3/2}a_0)$.
After multiplication by $\Gamma$, the two factors satisfy
\[
 \frac{\Gamma}{Lbd\sqrt h}\asymp\frac{\nu}{Ldh^2}=1,\qquad
 \frac{\Gamma e^{-cpd}}{Ld^{3/2}a_0}
 \lesssim \frac{b}{a_0}\sqrt{h/d}\le C ,
\]
where the last inequality follows from $a\ge\delta/d$ and $h^2=\delta^3/d$.
Combining the estimates for the wall collar, the critical ring and the complement, we obtain the bound for the slope. For $l<0$, we reflect the Fourier variable.
\end{proof}

\begin{proof}[Proof of Proposition~\ref{rw12:forced}]
\emph{Step 1. The divergence source.} Let $R=B(j_1,j_2/k)$. We first solve the problem with $U=W$ and
without curvature, and denote its solution by $\phi^0$. By Lemmas~\ref{rw12:mixed}, \ref{rw12:split}
and~\ref{rw12:mixedwall}, we have the bounds for its vorticity, its decomposition and its wall derivative, respectively. To replace $W$ by $U=\mathcal H\phi$, let
\[
 P_0e=\nu T(\mathcal H-T)\phi^0,\qquad \psi=\phi^0+e,
 \qquad P_0\psi=j_1'+j_2 .
\]
By Lemma~\ref{rw12:axis}, the source of $e$ is a divergence source of norm $O(R)$.
By Lemma~\ref{rw12:dual}, we include $e$ in the first component. If we write its equation with $T^2$, the additional divergence source is at most
$C\nu\|D_k(\mathcal H e,Te)\|_s\lesssim R$. Therefore, Lemma~\ref{rw12:mixedwall}
also gives $\Gamma|e'(1)|\lesssim R$.

\emph{Step 2. The curvature term.} Let $\psi=\psi_1+\psi_2$ be this decomposition.
We solve $\mathcal P v_j=-ilc\psi_j$ with the auxiliary boundary conditions
for $j=1,2$ and put $u=v_1+v_2$. The two parts of its source satisfy
\[
 R_1(ilc\psi_1)\lesssim A(\|D_k\psi_1\|_*+q\|\psi_1\|_s),\qquad
 R_0(ilc\psi_2)\lesssim Lq\delta\|\psi_2\|_s .
\]
For $\psi_1$, one derivative falls on $c\psi_1$, and for $\psi_2$,
only $\|c\psi_2/\kappa\|_s\le4\|\psi_2\|_s$ is used.
Let $u_0$ and $u_1$ be the solutions of the full auxiliary equation with the sources $F_0$ and $F_1$.
We apply Lemmas~\ref{rw12:strong} and~\ref{rw12:strongwall} with $R_1$
to $v_1,u_1$ and with $R_0$ to $v_2,u_0$, and add the estimates.

\emph{Step 3. Conclusion.} For the full solution, we take
\[
 \phi_1=\psi_1+u+u_0+u_1,\qquad \phi_2=\psi_2 .
\]
All four terms in $\phi_1$ have zero wall value, the support of $\phi_2$ is
unchanged, and no derivative of $\phi_2$ appears in the correction.
Since $m,\rho\le1$, the bounds for the vorticities of the three corrections
also bound their norms $B(\cdot)$. This proves \eqref{rw12:graph}. By Lemma~\ref{rw12:strong}
with zero source, the solution is unique.
\end{proof}

In Section~\ref{engv:coupling}, the estimate for $\Gamma|\phi'(1)|$ is applied to the numerator of the boundary correction. The denominator for the coupled system satisfies \eqref{engv:walllower} in the normalization \eqref{engv:functional}.

\section[The wall functional]{The wall functional in the transition region}
\label{engv:section}

For the velocity resolvent, the no-slip condition requires the poloidal potential and its derivative to vanish at the wall. We first solve the forced system with zero wall vorticity. To remove the remaining wall derivative, we subtract a multiple of the homogeneous coupled solution with unit wall vorticity. The coefficient is the ratio of the two wall derivatives, and we estimate both of them at the length scale $H$ of the wall layer defined below.

Let $1/2\le s<1$ and the axial period $2\pi/\ell_0$ be fixed. For the disk estimates we take $l\in\mathbb R$ with $L=|l|\ge\ell_0$. Only in the Fourier series do we restrict $l$ to $\ell_0\mathbb Z\setminus\{0\}$. Let $n\ge1$ be the azimuthal frequency. The estimates for negative $n$ follow by reflection in a meridional plane. We denote
\[
 k=(n^2/r^2+L^2)^{1/2},\quad \kappa=rk,\quad p=\kappa(1),\quad
 D_k=(\partial_r,k),\quad
 \|u\|_j^2=\int_0^1|u|^2r^{1-2j}\,dr,\quad \|u\|_* =\|u\|_0.
\]
We assume that $0<\nu\le\nu_0$, $\nu L^2\le2$ and
\begin{equation}
 \delta=(\nu/L)^{1/3},\quad \delta\le d=1-\Re\lambda\le c_0<1/4,
 \qquad |l\Im\lambda|\le\epsilon\sqrt{\nu L}.
 \label{engv:strip}
\end{equation}
Let
\begin{gather*}
 q=p+d^{-1},\qquad \widetilde q=k+d^{-1},\qquad
 H=(p+\delta^{-1}+\sqrt{Ld/\nu})^{-1},\\
 b=\min(1,(q\delta)^{3/4}),\qquad
 \Gamma=\nu bH^{-3/2},\qquad A=\sqrt{\nu Lp}.
\end{gather*}
Here $b$ is the value at the wall of
$\rho=\min(1,(Lq/\nu)^{1/4}(1-r+\sqrt{\nu q/L}))$.
Let $y=r^2-\Re\lambda$ and $\theta=\theta_0(y/d)$, where $\theta_0=1$
on $[-1/4,1/4]$ and $\theta_0$ is supported in $(-1/3,1/3)$. For functions
supported in this ring, we use the Fourier multiplier in $y$
\[
 m(\eta)=\frac q{(q^2+\min(\delta^{-1},
                       (\operatorname{sgn}(l)\eta)_+)^2)^{1/2}},
 \qquad
 B(u)=\|\rho(1-\theta)u\|_s+\|m\widehat{\theta u}\|_{L^2_\eta}.
\]
Here $\widehat f(\eta)=\int_{\mathbb R} e^{-iy\eta}f(y)\,dy$
after extension by zero from the ring,
and the norm of a tuple is defined componentwise.

\subsection{Mode equations and the two scalar estimates}
\label{engv:inputs}

The physical resolvent equation is
\[
il(\lambda-r^2)V-2rV_re_z-\nu\Delta_l V+\nabla_l P=F,\qquad
\operatorname{div}_l V=0 .
\]
Let
\[
 \Phi=-irV_r,\quad \Omega=(lrV_\theta-nV_z)/\kappa^2,\quad
 u=V_\theta-iV_r,\quad
 T=\frac{\kappa^2}{r}\partial_r\frac{r}{\kappa^2}\partial_r-k^2,
 \quad W=T\Phi .
\]
By the divergence equation and the definition of $\Omega$, we have
\[
 \begin{pmatrix}n&lr\\lr&-n\end{pmatrix}
 \binom{V_\theta}{V_z}=\binom{-\Phi'}{\kappa^2\Omega},\qquad
 \begin{pmatrix}n&lr\\lr&-n\end{pmatrix}^{\!2}=\kappa^2 I.
\]
Therefore, $V_\theta=-n\Phi'/\kappa^2+lr\Omega$ and
$V_z=-lr\Phi'/\kappa^2-n\Omega$. Let
$\mathcal H=\partial_r^2-r^{-1}\partial_r-n(n-2)/r^2-L^2$,
$D_-=\partial_r-n/r$ and
\[
 \mathcal P\phi=-\nu T\mathcal H\phi+il(\lambda-r^2)T\phi+
                   4in^2l\phi/\kappa^2,\qquad
 P_m=-\nu\Delta_{m,l}+il(\lambda-r^2),\quad m=n+1.
\]
For smooth $F$, we remove its natural pressure $P_F$, which satisfies
$\Delta_lP_F=\operatorname{div}_l F$ and $P_F'(1)=F_r(1)$. With
$a=nF_\theta+lr F_z$ and $c=r^{-1}-2L^2r/\kappa^2$, the remaining equations are
\begin{align}
 \mathcal P\Phi&=G-2\nu nT(u/r),&
 G&=-a'-ca+ir k^2F_r,\notag\\
 P_m u&=Z+iD_-\pi,&Z&=F_\theta-iF_r+iD_-P_F,\notag\\
 \Delta_{n,l}\pi&=-4l\Phi,&
 \pi'(1)&=i\nu(W-2nl\Omega)(1).
 \label{engv:system}
\end{align}
Here the equation and the boundary value for $\pi=P-P_F$ are obtained as follows. Taking the divergence and
using $\operatorname{div}_lV=0$ and $V_r=i\Phi/r$, we have
\begin{align*}
 \operatorname{div}_l\{il(\lambda-r^2)V-2rV_re_z\}
 &=-2ilrV_r-2ilrV_r=4l\Phi,\\
 \Delta_{n,l}(P-P_F)&=-4l\Phi .
\end{align*}
By the formula for $V_\theta$, the radial component of the vector Laplacian is
\begin{align*}
 (\Delta_lV)_r
 &=\left(\Delta_{n,l}-r^{-2}\right)\frac{i\Phi}{r}
       -\frac{2in}{r^2}V_\theta\\
 &=\frac ir\left[\Phi''+
      \left(-\frac1r+\frac{2n^2}{r\kappa^2}\right)\Phi'
                -k^2\Phi-2nl\Omega\right]
 =\frac ir(W-2nl\Omega).
\end{align*}
Since $V_r(1)=0$ and $P_F'(1)=F_r(1)$, the radial momentum equation gives
$\pi'(1)=\nu(\Delta_lV)_r(1)$.
For the first equation in \eqref{engv:system}, the divergence relation gives
\[
 \mathcal H\Phi-T\Phi
 =-\frac{2n^2}{r\kappa^2}\Phi'+\frac{2n}{r^2}\Phi
 =2n\left(\frac{u}{r}-l\Omega\right).
\]
Thus $-\nu T\mathcal H\Phi+2\nu nT(u/r)=-\nu TW+2\nu nlT\Omega$.
For the second equation, the horizontal Cartesian component
$V_1+iV_2=i e^{i\vartheta}u$, with $\vartheta$ the polar angle, has angular order $n+1$ and
$(\nabla_l P)_\theta-i(\nabla_l P)_r=-iD_-P$.
Moreover, $u=V_\theta+\Phi/r$, so that for $\Phi(1)=0$, we have
\[
 u(1)=-n\Phi'(1)/p^2+l\Omega(1),\qquad
 V|_{r=1}=0\quad\Longleftrightarrow\quad
              \Phi(1)=\Phi'(1)=\Omega(1)=0 .
\]
For $I=[1/2,1]$ and $\phi(1)=0$, let
\begin{align*}
 \PoloidalGraph(\phi)={}&\nu B((T\phi)')+\nu\|\widetilde q T\phi\|_s+
 \inf_{\phi=\phi_1+\phi_2}
 \{A(\|D_k\phi_1\|_*+q\|\phi_1\|_s)+L\delta q\|\phi_2\|_s\},\\
 \SpinGraph(u)={}&\nu B(\kappa\Delta_{m,l}u)+
 \nu\|\kappa\widetilde q(\partial_r,\widetilde q)u\|_s+
           \nu p\sqrt q\,|u'(1)|.
\end{align*}
Here the infimum is taken over the decompositions with $\phi_j(1)=0$ and
$\operatorname{supp}\phi_2\subset I$. For rough data, we take the completion of the smooth decompositions in this norm. For the sources
$G=G_1'+G_2+G_3+G_4$ and $Z=Z_1+Z_2+Z_3$, let
\begin{align*}
 R_G={}& B(G_1,G_2/k)+\delta q\|G_3/\kappa\|_s+
     \delta^{3/2}\sqrt p\,\|\kappa^{-1}(\partial_r,\widetilde q)G_4\|_*,\\
 R_Z={}& B(\kappa Z_1)+\delta q\|D_k Z_2\|_s+
      \delta^{3/2}\sqrt p\,(q\|D_k Z_3\|_s+\|Z_3''\|_*).
\end{align*}
The estimates hold for every such decomposition, so that we can take the infimum over the decompositions of each source. For $\mathcal P\phi=G$ with $\phi(1)=T\phi(1)=0$, by Proposition~\ref{rw12:forced}, there is a unique solution regular at the axis, and it satisfies
\begin{equation}
 \PoloidalGraph(\phi)+\Gamma|\phi'(1)|\le C_P R_G,\qquad\mathcal P\phi=G .
 \label{engv:poloidal}
\end{equation}
This includes divergence sources and sources without a derivative, whose wall trace is arbitrary.
For the regular Dirichlet solution of $P_m u=Z$, we prove that
\begin{equation}
 \SpinGraph(u)\le C_D R_Z,\qquad P_m u=Z,\quad u(1)=0 .
 \label{engv:spin}
\end{equation}
The constants $C_P$ and $C_D$ depend only on $s$, $\ell_0$ and the fixed cutoffs,
provided that $c_0,\nu_0,\epsilon$ are sufficiently small. We first estimate the
derivatives of $u$ which appear in the source of the poloidal equation, and then the norm $\SpinGraph(u)$.

\subsection{A scalar estimate for the pressure feedback}
\label{engv:scalar}

\begin{lemma}[Spin response to a differentiable source]\label{rw13:feedbackspin}
The regular solution of $P_m u=Z$ with $u(1)=0$ satisfies
\begin{equation}
 \nu\|kD_k u\|_s\le C_s\min(\delta^{3/2}\sqrt p,p^{-1})\|D_k Z\|_s .
 \label{engv:lowspin}
\end{equation}
\end{lemma}
\begin{proof}
\emph{Step 1. The energy estimates.} For $j=s,s+1$, let $D=\|D_k u\|_j$ and $U_0=\|u\|_j$. In the
equation divided by $L$, let $J_0$ be the norm of the source without a derivative,
and let $J_1$ be the dual energy norm of the divergence source. Integrating by parts, we have
\[
 \Re(-\Delta_{m,l}u,u)_j
 =\|u'-ju/r\|_j^2+(m^2-j^2)\|u/r\|_j^2+L^2U_0^2
 \ge c_s D^2 ,
\]
since $m=n+1\ge2>s+1$, and the corresponding sesquilinear form is bounded in the energy norm.
We take the imaginary part of the inner product with $u$ times a smooth approximation of the sign of
$\operatorname{sgn}(l)(\Re\lambda-r^2)$ which changes over a width $C\delta$.
Outside this ring, the left-hand side is at least $c\delta$ times the squared mass, and
all other terms are at most
\[
 C\{J_0U_0+J_1(D+U_0/\delta)+\delta^3D(D+U_0/\delta)\}.
\]
The ring has length $O(\delta)$ and lies in $r>1/2$ for small $c_0$.
Since $u(1)=0$, its squared mass is at most
$C\delta U_0D\le U_0^2/4+C'\delta^2 D^2$.
By Young's inequality in the imaginary part and coercivity in
the real part, respectively,
\begin{align*}
 \delta U_0^2&\lesssim_s \delta^3 D^2+\delta^{-1}J_0^2+
                            \delta^{-3}J_1^2,\\
 c_s\delta^3D^2&\le J_0U_0+J_1D+\epsilon\delta^{3/2}U_0^2 .
\end{align*}
Use $J_0 U_0\le \tau\delta U_0^2+(4\tau\delta)^{-1}J_0^2$
and choose first $\tau$ and then $\epsilon$ small depending only on $s$.
Substituting the first inequality into the second gives
\[
 D\le C_s(\delta^{-2}J_0+\delta^{-3}J_1),\qquad
 U_0\le C_s(\delta D+\delta^{-1}J_0+\delta^{-2}J_1).
\]
Let $\mathcal V_j$ be the completion of the regular functions with $v(1)=0$ in $\|D_k v\|_j$.
For a source $Z_0+Z_1$ in the original equation, $\nu=L\delta^3$ gives
\[
 \nu(D+\delta^{-1}U_0)\lesssim_s
 \delta\|Z_0\|_j+\|Z_1\|_{\mathcal V_j^*}.
\]
Here the duality is with respect to $r^{1-2j}\,dr$. In particular,
$\|\Delta_{m,l}g\|_{\mathcal V_j^*}\lesssim_s\|D_kg\|_j$ by integration
by parts, since $m\le2n$ and the test functions vanish at the wall.
For fixed parameters, the embedding of the form domain is compact, since
$D\ge\|u/r\|_j$ controls the mass near the axis and Rellich's theorem applies
away from it. By the estimate, the kernel is trivial,
and the scalar equation is solvable by the Fredholm alternative.

\emph{Step 2. The case $p\delta\ge1$.} We combine the estimates for $j=s$ and $j=s+1$ by
\[
 \|kf\|_s^2=L^2\|f\|_s^2+n^2\|f\|_{s+1}^2 .
\]
Let $G=\|D_k Z\|_s$. If $p\delta\ge1$, then $p U_0\le D$ and
$L|\Im\lambda|/(\nu p^2)\le\epsilon\sqrt\delta/(p\delta)^2$.
By the real part, we get $\nu D\lesssim_s p^{-1}\|Z\|_j$, and
combining the two weights, we obtain $\nu\|kD_ku\|_s\lesssim_s p^{-1}G$.

\emph{Step 3. The case $p\delta\le1$ near the axis.} Let $\chi$ be a cutoff with $\chi=1$ on $r<1/3$ and support in $r<1/2$,
let $u_i=\chi u$ and $u_o=(1-\chi)u$, and split $Z=Z_i+Z_o$ in the same way.
By Step~1, the terms with derivatives of the cutoff satisfy
\[
 E_i=-E_o=-\nu\big[2\chi'u'+(\chi''+\chi'/r)u\big],\qquad
 \|kE_i\|_s\lesssim_s\delta G .
\]
On the inner disk, $|\Re\lambda-r^2|\gtrsim1$. Adding a small multiple of
the imaginary part, taken with the sign for which the potential is positive, to the real part, we get
\[
 \delta^3\|D_k u_i\|_j^2+\|u_i\|_j^2
 \lesssim_s L^{-1}\|Z_i+E_i\|_j\|u_i\|_j .
\]
By Young's inequality and the identity in Step~2, we obtain
\[
\nu\|kD_k u_i\|_s\lesssim_s\delta^{3/2}\|k(Z_i+E_i)\|_s
\lesssim_s\delta^{3/2}G .
\]

\emph{Step 4. The case $p\delta\le1$ on the outer annulus.} Here $k\asymp p$ and
$\|Z_o'\|_2+p\|Z_o\|_2\lesssim_s G$.
Let $\eta$ be a cutoff which removes collars of width $O(\delta)$ around the critical
circle and at the wall, and let $a=\eta/(\lambda-r^2)$ and $g=aZ_o/(il)$.
By interpolation, $\|Z_o\|_\infty\lesssim_s p^{-1/2}G$.
Since the integral of $|r-\sqrt{\Re\lambda}|^{-4}$ outside the critical
collar is $O(\delta^{-3})$, we have $\|a\|_\infty\lesssim\delta^{-1}$
and $\|a'\|_{2,\mathrm{out}}\lesssim\delta^{-3/2}$. By the product rule, we get
\begin{align*}
 \nu p\|D_kg\|_s
 &\lesssim p\delta^3\!\left[\delta^{-1}(\|Z_o'\|_2+p\|Z_o\|_2)
                            +\delta^{-3/2}\|Z_o\|_\infty\right]\\
 &\lesssim(p\delta^2+\sqrt p\,\delta^{3/2})G
 \lesssim\sqrt p\,\delta^{3/2}G .
\end{align*}
The function $u_o-g$ vanishes at the wall and satisfies
\[
 P_m(u_o-g)=(1-\eta)Z_o+E_o+\nu\Delta_{m,l}g .
\]
On the two collars, $\|k(1-\eta)Z_o\|_s\lesssim\sqrt{p\delta}\,G$.
Applying Step~1 to the first two terms as sources without a derivative and to the last as a
divergence source, and adding $g$ and $u_i$, we obtain
\[
 \nu\|kD_ku\|_s
 \lesssim_s \big(\delta\sqrt{p\delta}+\delta^2+
                    \sqrt p\,\delta^{3/2}\big)G
 \lesssim_s\sqrt p\,\delta^{3/2}G .
\]
This completes the proof of \eqref{engv:lowspin}.
\end{proof}

\begin{lemma}[Spin generated by its boundary value]\label{rw13:spinlift}
The regular solution of $P_m u_B=0$ with $u_B(1)=B_0$ satisfies
\begin{equation}
 \nu\|kD_ku_B\|_s\le C_s\nu p H^{-1/2}|B_0| .
 \label{engv:spinlift}
\end{equation}
\end{lemma}
\begin{proof}
Let $g=B_0\chi((1-r)/H)$, where $\chi(0)=1$ and $\chi$ is supported in a
sufficiently short fixed interval. On the support of $g$, we have
\[
 pH\le1,\qquad LdH^2\le\nu,\qquad LH^3\le\nu
 \quad\Longrightarrow\quad |P_mg|\lesssim\nu H^{-2}|B_0|.
\]
On this set, the $L^2$ norm of a function vanishing at the wall is
at most $CH$ times the norm of its derivative. Therefore, the dual norm of the residual is
at most $C\nu H^{-1/2}|B_0|$ for both $j=s$ and $j=s+1$.
Step~1 of the proof of Lemma~\ref{rw13:feedbackspin} yields
\[
 \nu\|D_k(u_B-g)\|_j+\nu\|D_k g\|_j
 \lesssim_s\nu H^{-1/2}|B_0| .
\]
Multiplying the squared estimates by $L^2$ and $n^2$, respectively,
and adding them gives \eqref{engv:spinlift} on the whole disk.
\end{proof}

\subsection{The Dirichlet spin estimates}\label{engv:spinproof}
We write $\SpinGraph=\mathcal N_{\mathrm{spin},o}+\mathcal N_{\mathrm{spin},c}$, where the critical part is
$\mathcal N_{\mathrm{spin},c}=\nu\|m\widehat{\theta\kappa\Delta_{m,l}u}\|_2$.
Here the integer index of $\Delta_{m,l}$ is $n+1$, and $m(\eta)$ is
the Fourier symbol in the variable $y$. Let
$h_0=(\nu/(Ld))^{1/2}=\delta^{3/2}/\sqrt d$, which is the width of the wall layer
for $p\delta\le1$.

\begin{proposition}[Three forcing estimates for the spin]\label{rw13:spinall}
Let $P_mu=Z$ with $u(1)=0$, and let $N=\|\kappa D_k Z\|_s$ and
$N_2=\|Z''\|_*$. Uniformly under \eqref{engv:strip}, we have
\begin{align}
 \SpinGraph&\lesssim B(\kappa Z),&
 \SpinGraph&\lesssim\delta(q/p)N,\notag\\
 \mathcal N_{\mathrm{spin},o}&\lesssim q\delta^{3/2}p^{-1/2}N,&
 \mathcal N_{\mathrm{spin},c}&\lesssim\delta^{3/2}(qp^{-1/2}N+pq^{-1/2}N_2).
 \label{engv:spin-all}
\end{align}
In particular, applying these estimates to $Z_1$, $Z_2$ and $Z_3$, we obtain \eqref{engv:spin}.
\end{proposition}

\begin{lemma}[Ordinary diffusion and the lower derivatives]\label{wd:spinlow}
Assume \eqref{engv:strip}. Let $u$ be the regular solution of $P_m u=Z$ with $u(1)=0$, and let $P_*=\max(p,\delta^{-1})$. For $j=s,s-1$,
\[
 \nu\big(\|\Delta_{m,l}u\|_j+P_*\|D_ku\|_j+P_*^2\|u\|_j\big)
 \lesssim_s\|Z\|_j.
\]
Moreover, $\nu(q\|\kappa D_ku\|_s+q^2\|\kappa u\|_s)\lesssim B(\kappa Z)$.
\end{lemma}
\begin{proof}
\emph{Step 1. The first estimate.} Step~1 of the proof of Lemma~\ref{rw13:feedbackspin}
applies in these weights, since $m>|j|$. For $p\delta\ge1$, we also use
$\|D_k u\|_j\ge p\|u\|_j$ in the real part. This gives the bounds for $u$ and $D_ku$. Near the axis, the potential
has a fixed sign and is at least $cL$ in absolute value, so that the energy with a small multiple of the imaginary part gives the bound for $L\|u_i\|_j$, and the equation gives the bound for $\nu\Delta_{m,l}u_i$. On the
outer annulus, the weights are equivalent to $r\,dr$. Let $A_0=-\nu\Delta_{m,l}$ and $B_0=l(\Re\lambda-r^2)$. With the inner product linear in the first argument, we have
\begin{align*}
 \|(A_0+iB_0)u_o\|_*^2
 &=\|A_0u_o\|_*^2+\|B_0u_o\|_*^2+2\Im(A_0u_o,B_0u_o)_*,\\
 |\Im(A_0u_o,B_0u_o)_*|
 &=\nu\left|\Im\int_0^1 B_0' u_o'\bar u_o\,r\,dr\right|
 \lesssim \frac L{\nu P_*^3}\|Z\|_j^2\le C\|Z\|_j^2 .
\end{align*}
Here all other terms in the integration by parts are real. The terms with derivatives of the fixed cutoffs are at most $C\nu(\|D_ku\|_j+\|u\|_j)$, and
$|l\Im\lambda|\,\|u\|_j\lesssim\|Z\|_j$. The factor $\kappa$ is recovered by
$\|\kappa f\|_s^2=n^2\|f\|_s^2+L^2\|f\|_{s-1}^2$.

\emph{Step 2. The second estimate.} Both $m(\eta)$ and $\rho$ are at least $c\min(1,q\delta)$.
We prove that
\begin{equation}
 \nu(q\|\kappa D_ku\|_s+q^2\|\kappa u\|_s)
          \lesssim B(\kappa Z).
 \label{engv:spinlow}
\end{equation}
For $q\delta<1$, the norm $\|\kappa Z\|_s$ is at most $C(q\delta)^{-1}B(\kappa Z)$, and this factor is compensated by $q/P_*\le q\delta$. For $q\delta\ge1$, both weights are comparable
to one and $q\le 2P_*$. In this case, the first estimate also bounds $\nu B(\kappa\Delta_{m,l}u)$.
\end{proof}

\begin{lemma}[Critical and wall parts of the spin Laplacian]\label{wd:splitspin}
Under the assumptions of Lemma~\ref{wd:spinlow}, we have
\[
 \nu B(\kappa\Delta_{m,l}u)\lesssim B(\kappa Z),\qquad
 \nu\|\rho\kappa\Delta_{m,l}u\|_s\lesssim\|\rho\kappa Z\|_s .
\]
\end{lemma}
\begin{proof}
\emph{Step 1. The frozen operator.} Put
\[
 D_{\rm low}=\nu(q\|\kappa D_k u\|_s+q^2\|\kappa u\|_s).
\]
By \eqref{engv:spinlow}, $D_{\rm low}\lesssim B(\kappa Z)
\lesssim\|\rho\kappa Z\|_s$, since $\rho\gtrsim1$ on
$\operatorname{supp}\theta$. For $q\delta\ge1$ the lemma follows
from Lemma~\ref{wd:spinlow} and $\rho\asymp m(\eta)\asymp1$.
In the critical ring, let $v=\theta u$. In the variable
$y=r^2-\Re\lambda$, the radial Laplacian and the frozen operator are
\begin{align*}
 \Delta_{m,l}&=4(\Re\lambda+y)\partial_y^2+
                4\partial_y-m^2/(\Re\lambda+y)-L^2,\\
 P_0&=-4\nu\Re\lambda\,\partial_y^2-il y-l\Im\lambda .
\end{align*}
By reflecting the frequencies, we may assume $l>0$. Writing $J=P_0v$,
we have
\begin{align*}
 L\partial_\eta\widehat v+
 (4\nu\Re\lambda\,\eta^2-L\Im\lambda)\widehat v&=\widehat J,\\
 \widehat v(\eta)&=\frac1L\int_{-\infty}^{\eta}
 \exp\!\left(-4\delta^3\Re\lambda\int_\xi^\eta t^2\,dt+
                   \Im\lambda(\eta-\xi)\right)\widehat J(\xi)\,d\xi .
\end{align*}
With
$\ScaledFrequency=\delta\eta$ and $\ScaledSourceFrequency=\delta\xi$, by solving the
first-order Fourier equation, we see that the kernel from $P_0v$ to
$\nu v''$ is, up to constant factors,
$\ScaledFrequency^2 E(\ScaledFrequency,\ScaledSourceFrequency){\bf1}_{\ScaledSourceFrequency\le \ScaledFrequency}$ with
$|E|\le C\exp(-c\int_{\ScaledSourceFrequency}^{\ScaledFrequency} t^2dt)$. Here the factor from the spectral shift is bounded by
$\exp(C\epsilon\sqrt\delta(\ScaledFrequency-\ScaledSourceFrequency))$ and is included in
the cubic exponential. Since $m(\ScaledFrequency/\delta)/m(\ScaledSourceFrequency/\delta)\le1$ for $\ScaledSourceFrequency\le \ScaledFrequency$,
it suffices to bound the two integrals in Schur's test, namely
\begin{align*}
 \sup_{\ScaledFrequency\ne0}\int_{-\infty}^{\ScaledFrequency} \ScaledFrequency^2 e^{-c\int_{\ScaledSourceFrequency}^{\ScaledFrequency} t^2dt}\,d\ScaledSourceFrequency
 &\le\sup_{\ScaledFrequency\ne0}\int_{-\infty}^{\ScaledFrequency} \ScaledFrequency^2 e^{-c\ScaledFrequency^2(\ScaledFrequency-\ScaledSourceFrequency)/4}\,d\ScaledSourceFrequency=4/c,\\
 \sup_{\ScaledSourceFrequency}\int_{\ScaledSourceFrequency}^\infty \ScaledFrequency^2e^{-c\int_{\ScaledSourceFrequency}^{\ScaledFrequency} t^2dt}\,d\ScaledFrequency
 &=-c^{-1}\sup_{\ScaledSourceFrequency}\int_{\ScaledSourceFrequency}^\infty\partial_{\ScaledFrequency} e^{-c\int_{\ScaledSourceFrequency}^{\ScaledFrequency} t^2dt}\,d\ScaledFrequency=1/c .
\end{align*}
Here we used $\int_{\ScaledSourceFrequency}^{\ScaledFrequency} t^2dt=(\ScaledFrequency-\ScaledSourceFrequency)(\ScaledFrequency^2+\ScaledFrequency \ScaledSourceFrequency+\ScaledSourceFrequency^2)/3\ge \ScaledFrequency^2(\ScaledFrequency-\ScaledSourceFrequency)/4$.
Therefore, $\nu\|m\widehat{v''}\|_2\lesssim\|m\widehat{P_0v}\|_2$.

For a fixed cutoff $\chi(y/d)$, we have
\[
 \|m\,\widehat{y\chi(y/d) f}\|_2
 \le Cd\|m\widehat f\|_2,\qquad
 \frac{m(\eta)}{m(\xi)}\le 1+|\eta-\xi|/q,\quad qd\ge1 .
\]
In fact, with primes on $\theta$ denoting radial derivatives, we have
\begin{align*}
 P_0v&=\theta Z+4\nu y\,\partial_y^2v+\mathcal R,\\
 \mathcal R&=\nu\{4\partial_yv-(m^2/r^2+L^2)v
                  -2\theta'u'-(\theta''+r^{-1}\theta')u\},\\
 p\|\mathcal R\|_{L^2(dy)}
 &\lesssim\nu p\left(q\|u'\|_{s,\mathrm{ring}}
             +q^2\|u\|_{s,\mathrm{ring}}\right)\lesssim D_{\rm low}.
\end{align*}
Here $r\asymp1$, $\kappa\asymp p$ and $|\theta^{(j)}|\lesssim d^{-j}\le q^j$
on the ring. Let $M$ have symbol $m(\eta)$.
Both $\kappa/p$ and its inverse are bounded multipliers in
$\|M\cdot\|_2$ by the same symbol ratio estimate. Hence
\begin{align*}
 \nu p\|M\partial_y^2v\|_2
 &\lesssim \|M(\theta\kappa Z)\|_2+
        d\nu p\|M\partial_y^2v\|_2+D_{\rm low},\\
 \mathcal N_{\mathrm{spin},c}
 &\lesssim\nu p\|M\partial_y^2v\|_2+D_{\rm low}.
\end{align*}
The second inequality follows by expanding $\theta\Delta_{m,l}u$.
Choose $c_0$ small enough to absorb the term with $d\le c_0$.

\emph{Step 2. The wall collar.} For $0\le {\WallDistance}_w=1-r<cd$, we replace the potential by its wall
value. Let $\gamma$ be the root of $\gamma^2=il(\lambda-1)/\nu$ with
$\Re\gamma>0$. With $h_0=\delta^{3/2}/\sqrt d$, we have
$\Re\gamma\asymp|\gamma|\asymp h_0^{-1}$. The kernel of the inverse of
$-\nu\partial_{{\WallDistance}_w}^2+\nu\gamma^2$ with zero boundary value satisfies
\begin{align*}
 G(\WallDistance,t)&=\frac{e^{-\gamma|\WallDistance-t|}-e^{-\gamma(\WallDistance+t)}}{2\nu\gamma},\\
 Ld\frac{\rho(\WallDistance)}{\rho(t)}|G(\WallDistance,t)|
 &\lesssim h_0^{-1}(1+|\WallDistance-t|/h_0)e^{-c'|\WallDistance-t|/h_0}.
\end{align*}
Indeed, the ratio of the two values of $\rho$ is at most
$1+|\WallDistance-t|/\sqrt{\delta^3 q}$, and $qd\ge1$. The last function has a
bounded $L^1$ norm in each variable. For the localized function $u_w$, let
$f_w=(-\nu\partial_{{\WallDistance}_w}^2+\nu\gamma^2)u_w$. By Young's inequality and the equation, we have
\[
 Ld\|\rho u_w\|_2\lesssim\|\rho f_w\|_2,\qquad
 \nu\|\rho u_w''\|_2\le\|\rho f_w\|_2+\nu|\gamma|^2\|\rho u_w\|_2 .
\]
Take $u_w=\chi_w u$, where $\chi_w=1$ on $1-r<cd/2$ and vanishes
for $1-r\ge cd$, with $c<1/8$. Then $\theta\chi_w=0$.
The variation of the potential is $O(cLd)$ on this support. For
the fixed $c$ the derivatives of $\chi_w$ cost at most $C_c d^{-j}$
at order $j=1,2$. Therefore
\[
 p\|\rho f_w\|_2\le
 C\|\rho(1-\theta)\kappa Z\|_s+
 CcLd\,p\|\rho u_w\|_2+C_cD_{\rm low}.
\]
Choosing $c$ small enough absorbs the middle term in the mass estimate.
For $\zeta=(1-\chi_w)(1-\theta)$, we have $\rho\gtrsim_c1$ on its
support because $(q/\delta^3)^{1/4}d\ge1$. Thus
\begin{align*}
 \nu\|\kappa\Delta_{m,l}(\zeta u)\|_s
 &\lesssim\|\kappa P_m(\zeta u)\|_s\\
 &\lesssim_c\|\rho(1-\theta)\kappa Z\|_s+D_{\rm low}
\end{align*}
by Lemma~\ref{wd:spinlow}. Since $1-\theta=\chi_w+\zeta$ and both
commutators cost at most $C_cD_{\rm low}$, this proves the exterior
estimate. Repeating the last display with $\zeta=1-\chi_w$ gives the
second assertion with right-hand side $C_c\|\rho\kappa Z\|_s$.

\end{proof}

\begin{lemma}[Rough forcing at the critical circle and the wall]\label{rw13:roughspin}
The regular Dirichlet solution of $P_mu=Z$ satisfies $\SpinGraph(u)\lesssim_s B(\kappa Z)$
and
$\nu\|\rho\kappa\Delta_{m,l}u\|_s\lesssim_s\|\rho\kappa Z\|_s$.
\end{lemma}
\begin{proof}
By Lemmas~\ref{wd:spinlow} and~\ref{wd:splitspin}, we have the bounds for the lower derivatives,
for $B(\kappa\Delta_{m,l}u)$ and with the weight $\rho$. It remains to
estimate the terms with negative powers of $r$ near the axis and $u'(1)$.

For a fixed inner cutoff and $j=s,s-1$, we take the inner product of $-\Delta_{m,l}u_i$ with $u_i/r^2$ in the weight
with the exponent $j$. Its real part equals
\[
 \|(u_i'-(j+1)u_i/r)/r\|_j^2+
 (m^2-(j+1)^2)\|u_i/r^2\|_j^2+L^2\|u_i/r\|_j^2 .
\]
Since $m\ge2>1+s$, we get $m\|u_i'/r\|_j+m^2\|u_i/r^2\|_j
\lesssim_s\|\Delta_{m,l}u_i\|_j$.
Together with $q\gtrsim L$ and \eqref{engv:spinlow}, this gives
the terms of $\mathcal N_{\mathrm{spin},o}$ near the axis.

For $1-r<c/q$, we have $\theta=0$ and
$\int\rho^{-2}dr\le C/q$ by the definition of $\rho$. Let $I=(1-c/q,1)$. Averaging
the identity $u'(1)=u'(t)+\int_t^1u''(r)\,dr$ over $t\in I$, we get
\begin{align*}
 |u'(1)|&\le |I|^{-1/2}\|u'\|_{2,I}
          +\|\rho^{-1}\|_{2,I}\|\rho u''\|_{2,I},\\
 \sqrt q|u'(1)|&\lesssim q\|u'\|_{2,I}+\|\rho u''\|_{2,I}.
\end{align*}
On this collar, $\kappa\asymp p$.
Multiplying by $\nu p$ and using the bounds for the Laplacian and the lower
derivatives, we obtain the bound for $\nu p\sqrt q\,|u'(1)|$.
\end{proof}

\begin{lemma}[Exterior comparison with homogeneous wall data]\label{arch:spincomparison}
Let $p\delta\le1$, $N=\|\kappa D_kZ\|_s$,
$R_1=q\delta^{3/2}p^{-1/2}N$ and $\psi=1-\theta$.
There exists a regular function $V$ with $V(1)=0$ and
\[
 \nu\|\rho\kappa\Delta_{m,l}V\|_s
        +\|\rho\kappa(P_mV-\psi Z)\|_s\lesssim_s R_1 .
\]
\end{lemma}
\begin{proof}
\emph{Step 1. Smoothing.} Let $Z_h=(1-h_0^2\Delta_{m,l})_N^{-1}Z$ with homogeneous
Neumann data, and let $\mathfrak a_j$ be the form of $-\Delta_{m,l}$
with respect to $d\sigma_j=r^{1-2j}dr$. Taking the inner product of the smoothing equation with $Z_h-Z$, we have
\[
 \|Z_h-Z\|_j^2+h_0^2\Re\mathfrak a_j(Z_h,Z_h)
      =h_0^2\Re\mathfrak a_j(Z_h,Z).
\]
Here the boundary term vanishes by $Z_h'(1)=0$, and the cross term $-2j\int Z_h'\bar Z_h/r\,d\sigma_j$
is bounded by the other terms of the form since $m>|j|$. By the boundedness of
the form and summing over $j=s,s-1$ with the coefficients $n^2$ and $L^2$, we get
\[
 \|\kappa(Z_h-Z)\|_s+h_0\|\kappa D_kZ_h\|_s+
 h_0^2\|\kappa\Delta_{m,l}Z_h\|_s\lesssim h_0 N,
\]
where the last term follows from $h_0^2\Delta_{m,l}Z_h=Z_h-Z$. By interpolation on the outer annulus,
$\|Z_h\|_\infty\lesssim p^{-3/2}N$ there.

\emph{Step 2. The approximate solution.} Let $\alpha=\psi/(\lambda-r^2)$ and
$v=\alpha Z_h/(il)$, extended by zero to the critical ring. Then
\[
 il\Delta_{m,l}v=\alpha\Delta_{m,l}Z_h+2\alpha' Z_h'
                        +(\alpha''+r^{-1}\alpha')Z_h .
\]
On $r>1/2$, the norms of the three coefficients in $L^\infty$, $L^\infty$ and $L^2$
are at most $Cd^{-1}$, $Cd^{-2}$ and $Cd^{-5/2}$, respectively, where the last bound
follows from $\int_{|y|>cd}|y|^{-6}dy\lesssim d^{-5}$.
On $r<1/2$, we have $|\alpha'|\lesssim r$ and $|\alpha''|\lesssim1$.
Therefore,
\begin{align*}
 \nu\|\kappa\Delta_{m,l}v\|_s
 &\lesssim\delta^3\big((dh_0)^{-1}+d^{-2}+p^{-1/2}d^{-5/2}\big)N
 \lesssim R_1 .
\end{align*}
Indeed, $\delta^3/(dh_0)=h_0$ and $h_0N/R_1=\sqrt{p/d}/q\le1$, the
second coefficient is $h_0(\delta/d)^{3/2}$, and the third
multiplied by $N/R_1$ is $(\delta/d)^{3/2}/(qd)$.

\emph{Step 3. The wall value.} Let $w$ be a smooth function of width $ch_0$ at the wall with $w(1)=-v(1)$. On its support, we have
$\rho\lesssim b$, $ph_0\le1$, $\nu h_0^{-2}=Ld$ and $|\lambda-r^2|\lesssim d$.
Therefore,
\[
 \nu\|\rho\kappa\Delta_{m,l}w\|_s+\|\rho\kappa P_m w\|_s
 \lesssim p|Z_h(1)|b\sqrt{h_0}\lesssim R_1 ,
 \qquad \frac{b\sqrt{h_0}}{q\delta^{3/2}}\le(qd)^{-1/4}.
\]
Let $V=v+w$. Then $V(1)=0$ and
\[
 P_m V-\psi Z=\psi(Z_h-Z)-\nu\Delta_{m,l}v+P_m w.
\]
By Step~1, the first term is bounded in $\|\rho\kappa\,\cdot\|_s$
by $Ch_0N\le C R_1$. The other terms are bounded by Steps~2 and~3.
\end{proof}

\begin{lemma}[Outer derivatives for differentiable data]\label{rw13:outerspin}
For $Z$ and $u$ as in Proposition~\ref{rw13:spinall}, we have
\[
                  \mathcal N_{\mathrm{spin},o}(u)\lesssim q\delta^{3/2}p^{-1/2}N .
\]
\end{lemma}
\begin{proof}
\emph{Step 1. The lower derivatives.} If $p\delta\ge1$, the estimate follows from Lemma~\ref{rw13:roughspin} and $\|\kappa Z\|_s\lesssim N/p$,
since $q\delta^{3/2}\sqrt p\ge(p\delta)^{3/2}\ge1$. Let $p\delta\le1$ and
$R_1=q\delta^{3/2}p^{-1/2}N$. As in the proof of Lemma~\ref{rw13:feedbackspin}, we have
\[
 \nu(\|\kappa D_ku\|_s+\delta^{-1}\|\kappa u\|_s)
                 \lesssim_s\delta^{3/2}p^{-1/2}N .
\]
To verify the dependence on $p$, use the fixed cutoffs and the
commutators $E_i=-E_o$ in Lemma~\ref{rw13:feedbackspin}. Put
\[
 \mathcal D(f)=\nu(\|\kappa D_k f\|_s+\delta^{-1}\|\kappa f\|_s).
\]
Applying the ordinary estimate of Lemma~\ref{wd:spinlow} first to $u$,
we have
\[
 \|\kappa E_i\|_s+\|\kappa E_o\|_s
 \lesssim\delta\|\kappa Z\|_s\le\delta N/p .
\]
On the inner disk the signed energy estimate at $j=s,s-1$ yields
\[
 \mathcal D(u_i)
 \lesssim(\delta^{3/2}+\delta^2)\|\kappa(Z_i+E_i)\|_s
 \lesssim\delta^{3/2}N/p .
\]
On the outer annulus put $G=\|Z_o'\|_2+p\|Z_o\|_2\lesssim N/p$.
For the comparison function $g=aZ_o/(il)$ in Step~4 of that proof,
$\|a\|_2\lesssim\delta^{-1/2}$ and $\|a'\|_2\lesssim\delta^{-3/2}$.
Consequently
\begin{align*}
 \mathcal D(g)&\lesssim p\delta^3
      (\delta^{-1}+\delta^{-3/2}p^{-1/2})G
       \lesssim\delta^{3/2}p^{-1/2}N,\\
 \mathcal D(u_o-g)&\lesssim
       \delta p\sqrt{\delta/p}\,G+\delta\|\kappa E_o\|_s
            +\mathcal D(g)\lesssim\delta^{3/2}p^{-1/2}N .
\end{align*}
In the second line apply the dual estimate of
Lemma~\ref{rw13:feedbackspin} at $j=s,s-1$ to the equation for
$u_o-g$, using $m>|j|$, and sum with weights $n^2,L^2$.
This proves the claimed bound. Since $q\delta\le2$, it gives
$D_{\rm low}\le2q\mathcal D(u)\lesssim R_1$.

\emph{Step 2. The Laplacian.} Let $V$ be the function of Lemma~\ref{arch:spincomparison} and $\psi=1-\theta$.
The difference $E=\psi u-V$ satisfies $E(1)=0$ and
\[
 P_m E=\psi Z-P_mV-\nu[2\psi'u'+(\psi''+r^{-1}\psi')u].
\]
The terms with derivatives of $\psi$ are supported where $r\asymp1$, and by Step~1, they satisfy
\[
 \nu\|\rho\kappa[2\psi'u'+(\psi''+r^{-1}\psi')u]\|_s
 \lesssim R_1\left(\frac1{qd}+\frac{\delta}{qd^2}\right)\lesssim R_1 .
\]
By the second estimate of Lemma~\ref{rw13:roughspin},
\begin{align*}
 \nu\|\rho\kappa\Delta_{m,l}E\|_s
 &\lesssim\|\rho\kappa P_m E\|_s\lesssim R_1,\\
 \nu\|\rho\kappa\psi\Delta_{m,l}u\|_s
 &\le \nu\|\rho\kappa\Delta_{m,l}E\|_s
 +\nu\|\rho\kappa\Delta_{m,l}V\|_s+C R_1\lesssim R_1 .
\end{align*}
On the fixed inner disk $\rho=\psi=1$, and on the $c/q$ wall
collar $\psi=1$. Thus the divided energy at the axis and the trace
inequality in Lemma~\ref{rw13:roughspin} apply with this last bound
and $D_{\rm low}\lesssim R_1$, giving
$\mathcal N_{\mathrm{spin},o}(u)\lesssim R_1$.
\end{proof}

\begin{lemma}[Derivative gains in the critical ring]\label{rw13:criticalspin}
For $Z$ and $u$ as in Proposition~\ref{rw13:spinall}, we have
\[
 \mathcal N_{\mathrm{spin},c}(u)\lesssim\delta (q/p)N,\qquad
 \mathcal N_{\mathrm{spin},c}(u)\lesssim\delta^{3/2}\big(qp^{-1/2}N+pq^{-1/2}N_2\big).
\]
\end{lemma}
\begin{proof}
\emph{Step 1. Two kernel estimates.} If $p\delta\ge1$, then $q\asymp p$, and by Lemma~\ref{rw13:roughspin},
$\mathcal N_{\mathrm{spin},c}\lesssim N/p$. Both estimates follow. Let $p\delta\le1$,
so that $a=q\delta\le2$. We claim that, for $P_0v=J$ on the line,
\begin{align*}
 \nu\|m\widehat{v''}\|_2
 &\lesssim\delta\|J'\|_2+q\delta^{3/2}\|\widehat J\|_1,\\
 \nu\|m\widehat{v''}\|_2
 &\lesssim\delta^{3/2}q^{-1/2}(q^2\|J\|_2+\|J''\|_2).
\end{align*}
By reflection, we may assume $l>0$. Let $f(z)=\delta^{-1/2}\widehat J(z/\delta)$ and
$m_a(\ScaledFrequency)=a/(a^2+\min(1,{\ScaledFrequency}_+)^2)^{1/2}$. In the rescaled frequencies, the kernel is
$K_a(\ScaledFrequency,\ScaledSourceFrequency)=\mathbf1_{\ScaledSourceFrequency\le \ScaledFrequency}m_a(\ScaledFrequency)\ScaledFrequency^2 E(\ScaledFrequency,\ScaledSourceFrequency)$ with
$|E(\ScaledFrequency,\ScaledSourceFrequency)|\le C e^{-c(\ScaledFrequency-\ScaledSourceFrequency)^3}$. For $|\ScaledSourceFrequency|>1$, by the
Schur estimate in the proof of Lemma~\ref{wd:splitspin}, the
corresponding part is bounded by $C\||\ScaledSourceFrequency| f\|_2$. If $|\ScaledSourceFrequency|\le1$ and $\ScaledSourceFrequency\le \ScaledFrequency<0$, then
$\ScaledFrequency^2\le |\ScaledSourceFrequency|$. For $\ScaledFrequency\ge0$ and $|\ScaledSourceFrequency|\le1$, we have
\[
 m_a(\ScaledFrequency)\ScaledFrequency^2\le Ca(1+\ScaledFrequency^2),\qquad
 \sup_{|\ScaledSourceFrequency|\le1}\int_{\max(\ScaledSourceFrequency,0)}^\infty |K_a(\ScaledFrequency,\ScaledSourceFrequency)|^2\,d\ScaledFrequency\le Ca^2 .
\]
By Minkowski's inequality and the scaling of $f$, we get
\begin{align*}
 \nu\|m\widehat{v''}\|_2&\lesssim \||\ScaledSourceFrequency|f\|_2+a\|f\|_1\\
 &=\sqrt{2\pi}\,\delta\|J'\|_2+q\delta^{3/2}\|\widehat J\|_1 .
\end{align*}
For the second estimate, let $K_a^\sharp(\ScaledFrequency,\ScaledSourceFrequency)=K_a(\ScaledFrequency,\ScaledSourceFrequency)/(a^2+\ScaledSourceFrequency^2)$.
For $\ScaledFrequency<0$, we use $\ScaledFrequency^2\le \ScaledSourceFrequency^2$, and for $\ScaledFrequency\ge0$ and $|\ScaledSourceFrequency|\ge1$, we use
$\ScaledFrequency^2/\ScaledSourceFrequency^2\le2(1+|\ScaledFrequency-\ScaledSourceFrequency|^2)$. In both cases, the integrals of the kernel in each variable are
bounded. For $\ScaledFrequency\ge0$ and $|\ScaledSourceFrequency|\le1$, we have
\[
 \int_{-1}^1\int_{\max(\ScaledSourceFrequency,0)}^\infty|K_a^\sharp(\ScaledFrequency,\ScaledSourceFrequency)|^2\,d\ScaledFrequency\,d\ScaledSourceFrequency
 \le C a^2\int_{-1}^1\frac{d\ScaledSourceFrequency}{(a^2+\ScaledSourceFrequency^2)^2}\le C a^{-1}.
\]
Since $a\le2$, we obtain
\[
 \nu\|m\widehat{v''}\|_2\lesssim
 a^{-1/2}\|(a^2+\ScaledSourceFrequency^2)f\|_2
 \le\sqrt{2\pi}\,\delta^{3/2}q^{-1/2}\big(q^2\|J\|_2+\|J''\|_2\big).
\]

\emph{Step 2. The localized source.} Let $G=\|Z_o'\|_2+p\|Z_o\|_2\lesssim N/p$ for an outer cutoff equal to one
on the critical ring, and let $R_1=q\delta^{3/2}p^{-1/2}N$.
Apply the two estimates of Step~1 only to $J=\theta Z$.
For $v=\theta u$ the remaining source is
$P_0v-J=4\nu y\partial_y^2v+\mathcal R$ as in
Lemma~\ref{wd:splitspin}. Its contribution is estimated by the rough
Fourier bound, without differentiating $\mathcal R$. Indeed,
\[
 p\|M(P_0v-J)\|_2
 \lesssim d\nu p\|M\partial_y^2v\|_2+D_{\rm low},\qquad
 D_{\rm low}\lesssim R_1
\]
by Step~1 of Lemma~\ref{rw13:outerspin}. Decreasing $c_0$ absorbs
the first term. Denote the two right-hand sides of Step~1 by
$B_1(J)$ and $B_2(J)$. By linearity,
\[
 \mathcal N_{\mathrm{spin},c}(u)
 \lesssim p\min\{B_1(J),B_2(J)\}+R_1 .
\]
Extending $Z$ from the annulus and using the Cauchy--Schwarz inequality
with $(p^2+\eta^2)^{-1/2}$ and the uniform $L^1$ norm of the Fourier transform of
the rescaled cutoff, we have
$\|\widehat{\theta Z}\|_1\lesssim p^{-1/2}G$. By $\|Z\|_\infty\lesssim p^{-1/2}G$ on the annulus and $\|\theta'\|_2\lesssim\sqrt q$, we also have $\|(\theta Z)'\|_2\lesssim(q/p)^{1/2}G$.
Since $p\delta\le1$ and $q/p\ge1$, we obtain
\[
 pB_1(J)+R_1\lesssim
 \delta(q/p)^{1/2}N+q\delta^{3/2}p^{-1/2}N
 \lesssim\delta(q/p)N .
\]
For the second estimate, we have
\[
 q^2\|\theta Z\|_2+\|(\theta Z)''\|_2
                  \lesssim N_2+(q/p)^{3/2}N .
\]
Indeed, if $q\asymp p$, the terms with derivatives of the cutoff are at most $CpG$. If $q\gg p$,
then $d\asymp q^{-1}$, and the terms with two derivatives of the cutoff
or with $q^2$ are at most $Cq^{3/2}p^{-1/2}G$ by the length of their
support. The terms with one derivative of the cutoff are at most $CqG$, and the change of variables from
$r$ to $y$ adds only a term with a first derivative. Multiplying by
$p\delta^{3/2}/\sqrt q$, we obtain the last inequality in \eqref{engv:spin-all}.
\end{proof}

\begin{proof}[Proof of Proposition~\ref{rw13:spinall}]
The first estimate is Lemma~\ref{rw13:roughspin}. If $p\delta\le1$,
Lemma~\ref{rw13:outerspin} gives $\mathcal N_{\mathrm{spin},o}\lesssim\delta(q/p)N$ by
$\sqrt{p\delta}\le1$. If $p\delta\ge1$, we use $\mathcal N_{\mathrm{spin},o}\lesssim N/p$.
Together with Lemma~\ref{rw13:criticalspin}, we obtain the other estimates.
Applying them to $Z_1$, $Z_2$ and $Z_3$ and using $\kappa\le p\le q$, we get
\eqref{engv:spin}, where the wall values of $Z_2$ and $Z_3$ are arbitrary.
Indeed,
\[
 \frac qp\|\kappa D_k Z_2\|_s\le q\|D_kZ_2\|_s,\qquad
 \frac q{\sqrt p}\|\kappa D_k Z_3\|_s+
 \frac p{\sqrt q}\|Z_3''\|_*
 \le\sqrt p\big(q\|D_kZ_3\|_s+\|Z_3''\|_*\big).
\]
For fixed parameters the mixed norm of the rough source is equivalent
to the ordinary weighted norm. For the first-derivative estimates,
cutting off the data at $r<\varepsilon$ costs at most
$C\|\kappa Z/r\|_{s,r<2\varepsilon}$ in the cutoff derivative,
which tends to zero. On the remaining annulus smooth approximation
allows arbitrary traces at $r=1$. The second derivative of $Z$ was
used only for $\theta Z$ in the interior ring, where the approximation
can be taken in $H^2$. This gives the same bounds for general data
without any additional condition at the axis or wall.
\end{proof}

\subsection{The normalized wall functional and the coupling theorem}
\label{engv:coupling}

At $r=1$, by the reconstruction formulas, $V_r(1)=i\Phi(1)$ and
\[
 \binom{V_\theta}{V_z}(1)
 =-\frac{\Phi'(1)}{p^2}\binom{n}{l}
              +\Omega(1)\binom{l}{-n},\qquad
 |V_\theta(1)|^2+|V_z(1)|^2
 =\frac{|\Phi'(1)|^2}{p^2}+p^2|\Omega(1)|^2 .
\]
The two column vectors are orthogonal. Therefore, if $\Phi(1)=\Omega(1)=0$,
the only remaining tangential velocity is in the direction $(n,l)$, with the coefficient
$-\Phi'(1)/p^2$. The auxiliary problem with $W(1)=0$ determines this coefficient,
and we change it by adding a multiple of the homogeneous solution with $W(1)=1$. To measure
the size of this correction, let
\[
 \mathcal N(\Phi,u)=\PoloidalGraph(\Phi)+\SpinGraph(u)+\nu\sqrt q\,|(T\Phi)(1)|.
\]
We record two comparisons used below. Since $\delta\le d$, $qd\ge1$,
$q\le p+\delta^{-1}$ and $H\le\delta^{3/2}/\sqrt d$, we have
\[
 qH\le\min\left\{1,\frac{(q\delta)^{3/2}}{\sqrt{qd}}\right\}
 \le b^2,\qquad
 \frac{H}{b}\le\frac bq\le\frac1q\le d .
\]
On $0\le 1-r\le cH$ with $c\le1/4$, we have
$y=d-(1-r^2)\ge d/2$, so that $\theta=0$. Moreover,
\[
 H\le\sqrt{\delta^3q},\qquad
 b\le\rho(r)\le\min\{1,(1+c)(q\delta)^{3/4}\}\le(1+c)b .
\]

\begin{lemma}[Identification of the homogeneous wall field]\label{node:wallfield}
Let $(\Phi,u,\pi)$ be a regular solution of \eqref{engv:system} with $G=Z=0$,
$\Phi(1)=\Omega(1)=0$ and $W(1)=1$. Then
$U=W-2nl\Omega$, $W=T\Phi$ and $\Phi$ solve the homogeneous system
\eqref{engwk:sys} with $(\Phi,W,U)(1)=(0,1,1)$.
\end{lemma}
\begin{proof}
\emph{Step 1. The operator $G$.} Let $Q=il(\lambda-r^2)$ and $c_T=1/r-2L^2r/\kappa^2$.
For a vector field $F_*$, let $a[F_*]=n(F_*)_\theta+lr(F_*)_z$ and
$G[F_*]=-a[F_*]'-c_Ta[F_*]+ir k^2(F_*)_r$. The operator $G$ vanishes on
gradients, since $(\kappa^2/r)'+c_T\kappa^2/r=0$.
For a solenoidal field, we have $a[F_*]=-\Phi[F_*]'$ and $G[F_*]=T\Phi[F_*]$.
The reconstructed velocity $V$ is solenoidal, and
\[
 U=\Phi[\Delta_l V]=W-2nl\Omega=\mathcal H\Phi-2nu/r .
\]
Here we used the first identity in \eqref{engrec:twist}, which holds pointwise for solenoidal fields, since its proof uses only the radial component of the vector Laplacian and no condition on the tangential trace. The last equality follows from
$u=-n\Phi'/\kappa^2+lr\Omega+\Phi/r$ and the formula for $\mathcal H\Phi-T\Phi$.

\emph{Step 2. The momentum equation.} Let
$E=QV-2rV_re_z-\nu\Delta_l V+\nabla_l\pi$.
By the equation and the wall value of $\pi$ in \eqref{engv:system}, we have
$\operatorname{div}_l E=0$ and $E_r(1)=0$, and by the equation for $u$, $E_\theta-iE_r=0$.
Since $a[V]=-\Phi'$, $Q'=-2ilr$ and $V_r=i\Phi/r$, we get
\begin{align*}
 G[QV]&=QW-2ilr\Phi',\\
 G[-2rV_re_z]&=2ilr\Phi'+4iln^2\Phi/\kappa^2,\\
 G[E]&=QW+4iln^2\Phi/\kappa^2-\nu T U
       =\mathcal P\Phi+2\nu nT(u/r)=0 .
\end{align*}
Therefore, $T\Phi[E]=0$ with $\Phi[E](1)=0$.
We justify the axis condition also for the solution constructed in
the completed graph in Lemma~\ref{rw13:wallcost}. At fixed parameters,
$m(\eta)$ and $\rho$ are bounded below by positive constants. Hence
\[
 \|W'\|_s+\|W/r\|_s+\|u/r^2\|_s<\infty,\qquad
 \|U/r\|_s\lesssim\|W/r\|_s+n\|u/r^2\|_s<\infty
\]
by Lemma~\ref{rw12:axis} and $U=W+(\mathcal H-T)\Phi-2nu/r$.
Since $\Phi=T_D^{-1}W$, the Dirichlet energy controls $\Phi/r$ in
$L^2(r\,dr)$. The pressure lies in $H^1(D)$ by the Neumann problem. Thus
$E_r=iQ\Phi/r-i\nu U/r+\pi'\in L^2(r\,dr)$.
The singular solution of $T\Phi[E]=0$ behaves as $r^{-n}$,
which is excluded by $\Phi[E]/r\in L^2(r\,dr)$. Taking the inner
product with $\Phi[E]$ in $r\,dr/\kappa^2$ now gives
$\Phi[E]=0$, and therefore $E_r=E_\theta=0$.
By the divergence equation and $l\ne0$, we also have $E_z=0$. The last
line of the display is the second equation of \eqref{engwk:sys}.

\emph{Step 3. The first equation.} We apply $\Phi[\Delta_l\,\cdot\,]$ to $E=0$ and
use $S=2\Delta_{n,l}-T$. By the two identities in
\eqref{engrec:twist} for $V$ and the first one for $\Delta_l V$, we have
\begin{align*}
 \Phi[\Delta_l^2 V]
 &= T U-2nl\big(S\Omega+2nl W/\kappa^4\big)\\
 &= (T+S)U-\big(S+4n^2L^2/\kappa^4\big)W
 =2\Delta_{n,l} U-T^*W .
\end{align*}
The field $\Delta_l(rV_re_z)$ has zero radial component. For the
transport and pressure terms, by the product rule in Cartesian components and
$\Delta_{n,l}\pi=-4l\Phi$, we have
\[
 \Phi[\Delta_l(QV)] = Q U-4ilr\Phi',
 \qquad \Phi[\nabla_l\Delta_{n,l}\pi]=4ilr\Phi' .
\]
The terms with $\Phi'$ cancel, which gives the first equation. Finally,
$U(1)=W(1)-2nl\Omega(1)=1$.

For completeness, the two scalar equations give regularity across
the axis without differentiating a distribution supported at $r=0$.
Indeed they hold first on $0<r<1$, and
\[
 TU=\nu^{-1}(QW+4iln^2\Phi/\kappa^2),\qquad
 \Delta_{n,l}(2U-W)
 =\nu^{-1}QU+(T^*-\Delta_{n,l})W .
\]
Here $U,W,\Phi$ are in the angular $H^1(D)$ space by the graph bounds
and Lemma~\ref{rw12:axis}. In particular, the spin term in $U=\mathcal H\Phi-2nu/r$ satisfies
\[
 \|(u/r)'\|_s+\|(u/r)/r\|_s
 \le \|u'/r\|_s+2\|u/r^2\|_s<\infty .
\]
Both right-hand sides are in $L^2(D)$, since $T^*-\Delta_{n,l}$
is a first-order operator with smooth Cartesian coefficients.
The residuals belong to $H^{-1}(D)$ and are supported at the origin,
so they vanish. Indeed a logarithmic cutoff equal to one on $r<t^2$
and zero on $r>t$ has squared $H^1$ norm $O(1/|\log t|)$.
Testing a residual against the product of this cutoff with a smooth
test function and letting $t\downarrow0$ proves the claim.
Interior elliptic regularity for $TU$, $\Delta_{n,l}(2U-W)$ and
$T\Phi=W$ then gives smoothness by induction.
\end{proof}

\begin{lemma}[The wall slope and its normalization]\label{rw13:moment}
Let $h_T$ be the solution of $Th_T=0$ with $h_T(1)=1$ which is regular at the axis. For $W=T\Phi$ and
$\Phi(1)=0$, let
\begin{equation}
 \mathfrak w(W)=\frac1H\int_0^1
              W(r)h_T(r)\frac{\kappa(1)^2}{\kappa(r)^2}r\,dr
              =\frac{\Phi'(1)}H .
 \label{engv:functional}
\end{equation}
Let $b_*$ be the homogeneous solution of the full velocity system with
$(\Phi,W,\Omega)(1)=(0,1,0)$. Then
\begin{equation}
 |\mathfrak w(W_{b_*})|\ge c_b>0 .
 \label{engv:walllower}
\end{equation}
\end{lemma}
\begin{proof}
Let $\mu_T(r)=r/\kappa(r)^2$. The function $h_T$ exists by the coercivity of $-T$ in $\mu_T\,dr$.
Since both $\Phi$ and $h_T$ vanish at the axis to the order $r^n$, the
boundary term there is zero. By
$\mu_T(1)=p^{-2}$ and Green's identity, we have
\begin{align*}
 \int_0^1 W h_T\mu_T\,dr
 &=\big[\mu_T(\Phi'h_T-\Phi h_T')\big]_0^1
 =p^{-2}\Phi'(1).
\end{align*}
This gives \eqref{engv:functional} for smooth modes, and by
density in the weighted graph norm, in general.

The field $b_*$ is constructed in Lemma~\ref{rw13:wallcost} using
Lemma~\ref{rw13:auxiliary}. Neither proof uses a lower bound for the slope.
Lemma~\ref{node:wallfield} identifies the triple $(\Phi,W,U)$ with the
solution of Theorem~\ref{rw11:wall}. Denote the inverse length $A$ of
that theorem by $A_{\rm w}$ here. Take $\epsilon\le1$ and
$\nu_0,\epsilon$ within the bounds of that theorem. Then
\begin{align*}
 |\Im\lambda|&\le\epsilon\sqrt{\nu/L}=\epsilon\delta^{3/2},&
 d\le|\lambda-1|&\le d(1+\epsilon^2\delta)^{1/2},\\
 A_{\rm w}&=p+\delta^{-1}+\sqrt{L|\lambda-1|/\nu},&
 H^{-1}\le A_{\rm w}&\le 2^{1/4}H^{-1}.
\end{align*}
Consequently, if $c$ is the constant of Theorem~\ref{rw11:wall}, then
\[
 |\mathfrak w(W_{b_*})|
 =H^{-1}|\Phi_{b_*}'(1)|\ge \frac{c}{HA_{\rm w}}
 \ge 2^{-1/4}c=:c_b .
\]
This proves \eqref{engv:walllower}. For negative $l$, the same
constant is obtained by complex conjugation and reflection.
\end{proof}

\begin{lemma}[Pressure generated by a poloidal displacement]\label{rw13:neumann}
For any admissible decomposition $\Phi=\Phi_1+\Phi_2$ in $\PoloidalGraph(\Phi)$, let
$\Delta_{n,l}\pi_j=-4l\Phi_j$ with $\pi_j'(1)=0$, and let $z_j=D_-\pi_j$. Then
\[
 \|D_kz_j\|_s\le C_s L\|\Phi_j\|_s,\qquad
 \|z_1''\|_*\le C_{\ell_0} L\|D_k\Phi_1\|_* .
\]
\end{lemma}
\begin{proof}
\emph{Step 1. The first estimate.} We first consider smooth regular data. Let $m=n+1\ge2$. For
$\phi=\Phi_j$ and $z=D_-\pi_j$, we have
\begin{align*}
 (\partial_r+m/r)z&=L^2\pi_j-4l\phi,\\
 -\Delta_{m,l}z&=4l(\partial_r-n/r)\phi,\\
 z'(1)+(m+L^2/n)z(1)&=-4l\phi(1) .
\end{align*}
The last identity follows from $\pi_j'(1)=0$ and $\pi_j(1)=-z(1)/n$.
We retain $\phi(1)$ in this calculation to see that no wall trace
is needed in the estimate. For $\sigma=s,0,1$, let
$d\mu_\sigma=r^{1-2\sigma}dr$. Integrating by parts and using the Robin
condition, we get
\begin{align*}
 &\|z'-\sigma z/r\|_\sigma^2
 +(m^2-\sigma^2)\|z/r\|_\sigma^2+L^2\|z\|_\sigma^2
 +(m+L^2/n)|z(1)|^2\\
 &\hspace{12mm}=-4l\Re\int_0^1
   \phi\left(\overline{z'}+(m-2\sigma)\bar z/r\right)d\mu_\sigma .
\end{align*}
At $r=0$, we have $z=O(r^m)$ and $\phi=O(r^n)$,
so that the boundary terms vanish for the three exponents. At the wall,
\[
 -\Re\big(z'(1)\overline{z(1)}\big)
 =(m+L^2/n)|z(1)|^2+4l\Re\big(\phi(1)\overline{z(1)}\big).
\]
The last term cancels the endpoint term from integrating $4l\phi'$.
Since $m\ge2$ and $0\le\sigma\le1$, the first two
terms are at least $c(\|z'\|_\sigma^2+m^2\|z/r\|_\sigma^2)$.
By the Cauchy--Schwarz inequality, $\|D_kz\|_\sigma\lesssim L\|\phi\|_\sigma$, and
for $\sigma=s$, we obtain the first estimate.

\emph{Step 2. The second estimate.} For $\phi=\Phi_1$, combining the
estimates for $\sigma=1$ and $\sigma=0$, we get
\[
 \|kD_k z_1\|_*^2=n^2\|D_k z_1\|_1^2+L^2\|D_kz_1\|_*^2
 \lesssim L^2\|k\Phi_1\|_*^2 .
\]
Since $m\le2n$, by the equation for $z_1$, we obtain
\[
 \|z_1''\|_*\le
 \|z_1'/r\|_*+\|(m^2/r^2+L^2)z_1\|_*
       +4L\|D_-\Phi_1\|_*
 \lesssim L\|D_k\Phi_1\|_* .
\]
For general data, we approximate $\Phi_1$ in the energy norm and $\Phi_2$ in the
weighted $L^2$ norm by smooth functions with zero wall value. By the first
estimate, the corresponding pressure gradients converge, so that the estimates
hold without a derivative of $\Phi_2$ and without a
wall trace of $\Phi_2$.
\end{proof}

\begin{lemma}[Contraction for the auxiliary wall conditions]\label{rw13:auxiliary}
Let $\Phi_a(1)=W_a(1)=\Omega_a(1)=0$ in \eqref{engv:system}, and let
\[
 E_{\mathrm{pol},a}=\PoloidalGraph(\Phi_a)+\Gamma|\Phi_a'(1)|,\quad
 K_u=\nu\|kD_ku\|_s,\quad \eta_r=C_r(q^{-1}+H/b).
\]
Here $C_a$ and $C_r$ depend only on $s$, $\ell_0$ and the constants in the scalar
estimates. We choose $c_0,\nu_0,\epsilon$ such that $\eta_r\le1/2$ under
\eqref{engv:strip}. Then the auxiliary solution exists and satisfies
\[
               E_{\mathrm{pol},a}+\SpinGraph(u_a)\le\frac{C C_a}{1-\eta_r}(R_G+R_Z).
\]
\end{lemma}
\begin{proof}
\emph{Step 1. The poloidal estimate.} Here $\pi_a'(1)=0$ and
$u_a(1)=B_0=-n\Phi_a'(1)/p^2$. Write
\begin{align*}
 -2\nu nT(u/r)&=J_1'+J_2,\qquad J_1=-2\nu n(u/r)',\\
 J_2&=-2\nu n\big[c(u/r)'-k^2u/r\big],\qquad
 B(J_1,J_2/k)\lesssim K_u .
\end{align*}
Here the last estimate follows from $|c|\le r^{-1}\le k$ and $n/r\le k$, since
\begin{align*}
 n|(u/r)'|&\le(n/r)|u'|+(n/r^2)|u|
                \le k|u'|+k^2|u|,\\
 \frac n k|c(u/r)'-k^2u/r|
 &\le n|(u/r)'|+k(n/r)|u|\le k|u'|+2k^2|u|,
\end{align*}
and since $0\le\rho,m\le1$ and $r\asymp1$ on the critical ring give
$B(f)\lesssim\|f\|_s$. Write $\mathcal J u=-2\nu nT(u/r)$ and
\[
 \|J\|_{\mathscr F}=\inf_{J=J_1'+J_2}B(J_1,J_2/k).
\]
Thus $\|\mathcal J u\|_{\mathscr F}\le C_J K_u$. With $G+\mathcal J u$
as the source, Proposition~\ref{rw12:forced} gives
$E_{\mathrm{pol},a}\le C_P(R_G+C_J K_u)$.

\emph{Step 2. The estimate for $K_u$.} Let $u=u_Z+u_\pi+u_B$, where $u_Z$ and $u_\pi$ are the Dirichlet solutions with the sources $Z$
and $iD_-\pi$, and $u_B$ is the homogeneous solution with the boundary value $B_0$.
By $k\le\kappa\widetilde q$, $k\le\widetilde q$ and \eqref{engv:spin},
$K_{u_Z}\le \SpinGraph(u_Z)\le C_D R_Z$. For
$u_\pi$, let $c_p=\min(\delta^{3/2}\sqrt p,p^{-1})$. We have
\[
 \frac{Lc_p}{A}=\min\{1,(p\delta)^{-3/2}\}\le1,\qquad
 \frac{c_p}{\delta}=\min\{\sqrt{p\delta},(p\delta)^{-1}\}\le1 .
\]
By Lemmas~\ref{rw13:feedbackspin} and~\ref{rw13:neumann}, for each decomposition of $\Phi_a$, we get
\begin{align*}
 K_{u_\pi}&\lesssim Lc_p(\|\Phi_1\|_s+\|\Phi_2\|_s)\\
 &\le q^{-1}\big[Aq\|\Phi_1\|_s+L\delta q\|\Phi_2\|_s\big].
\end{align*}
Taking the infimum, we have $K_{u_\pi}\lesssim q^{-1}E_{\mathrm{pol},a}$.
By Lemma~\ref{rw13:spinlift}, we also have
\[
 K_{u_B}\lesssim\nu pH^{-1/2}|B_0|
 \le\nu H^{-1/2}|\Phi_a'(1)|
 = (H/b)\Gamma|\Phi_a'(1)|.
\]
Let $C_\pi,C_B$ be the respective constants in the last two estimates.
Taking all bounds at least one, we put
\[
 C_a=C_P\max(1,C_J C_D),\qquad
 C_r=C_P C_J\max(C_\pi,C_B)
\]
and obtain
\[
 E_{\mathrm{pol},a}\le C_a(R_G+R_Z)+C_r(q^{-1}+H/b)E_{\mathrm{pol},a} .
\]

\emph{Step 3. Existence.} First fix a strip on which
Theorem~\ref{rw11:wall}, Proposition~\ref{rw12:forced} and the scalar
spin estimates hold. Keep their constants when shrinking this strip.
Since $H/b\le q^{-1}\le d$, taking $c_0\le (4C_r)^{-1}$ gives
\[
 \eta_r=C_r(q^{-1}+H/b)\le 2C_r c_0\le\tfrac12 .
\]
Let $\mathcal S$ be the scalar inverse in \eqref{engv:poloidal}.
Given $\phi$, write $\mathcal V\phi=u_\pi+u_B$, using the zero-flux
pressure driven by $\phi$ and the wall value $-n\phi'(1)/p^2$.
Set $\mathcal T=\mathcal J\mathcal V\mathcal S$. For the unknown flux
$J=\mathcal J u_a$ we have
\begin{align*}
 \Phi_a&=\mathcal S(G+J),& u_a&=u_Z+\mathcal V\Phi_a,\\
 J&=J^{(0)}+\mathcal T J,&
 J^{(0)}&=\mathcal J(u_Z+\mathcal V\mathcal S G).
\end{align*}
For fixed parameters $B$ is equivalent to the weighted $L^2$ norm.
The kernel of $(J_1,J_2/k)\mapsto J_1'+J_2$ is closed by distributional
convergence on $(0,1)$. Thus the quotient $\mathscr F$ is complete.
Steps~1 and~2 imply
\[
 \|\mathcal TJ\|_{\mathscr F}\le\eta_r\|J\|_{\mathscr F},\qquad
 \|J^{(0)}\|_{\mathscr F}\le C_J C_D R_Z+\eta_r R_G .
\]
The unique solution is given by
\[
 J=\sum_{j=0}^\infty\mathcal T^jJ^{(0)},\qquad
 E_{\mathrm{pol},a}\le C_P(R_G+\|J\|_{\mathscr F})
          \le\frac{C_a(R_G+R_Z)}{1-\eta_r}.
\]

\emph{Step 4. The norm of $u_a$.} We take $iz_2$ as a part of $Z_2$ and $iz_1$ as a part of
$Z_3$. By Lemma~\ref{rw13:neumann}, the corresponding terms in $R_Z$ are bounded by
\[
 CL\delta q\|\Phi_2\|_s,\qquad
 CA\big(q\|\Phi_1\|_s+\|D_k\Phi_1\|_*\big),
\]
respectively. Let $g_B=B_0\chi((1-r)/H)$ be the lift in the proof of Lemma~\ref{rw13:spinlift}. On its support, we have
$\theta=0$, $\rho\lesssim b$, $|P_mg_B|\lesssim\nu H^{-2}|B_0|$ and $\kappa\asymp p$. Therefore,
\begin{align*}
 B(\kappa P_mg_B)+\nu B(\kappa\Delta_{m,l}g_B)
 &\lesssim\nu p b H^{-3/2}|B_0|,\\
 \nu\|\kappa\widetilde q(\partial_r,\widetilde q)g_B\|_s
 &\lesssim\nu p q H^{-1/2}(1+qH)|B_0|,\\
 \nu p\sqrt q\,|g_B'(1)|&\lesssim\nu p\sqrt q H^{-1}|B_0|.
\end{align*}
Since $qH\le b^2\le1$, both $qH(1+qH)$ and
$\sqrt{qH}$ are bounded by $Cb$, and the last two lines are also bounded by $C\nu p b H^{-3/2}|B_0|$.
Since $p|B_0|\le|\Phi_a'(1)|$,
these terms are at most $C\Gamma|\Phi_a'(1)|\le CE_{\mathrm{pol},a}$. Applying \eqref{engv:spin} to
$u_a-g_B$ and taking the infimum over the decompositions of $\Phi_a$, we obtain the lemma.
\end{proof}

\begin{lemma}[Upper bound for the normalized homogeneous field]\label{rw13:wallcost}
There is a solution $b_*$ of the homogeneous system \eqref{engv:system}
with $(\Phi,W,\Omega)(1)=(0,1,0)$. It satisfies
\[
              \mathcal N(\Phi_{b_*},u_{b_*})\le C_b\nu bH^{-1/2}.
\]
\end{lemma}
\begin{proof}
\emph{Step 1. The lift.} Let $\chi$ be a smooth cutoff with $\chi=1$ near zero, and let
\[
 \Psi=\tfrac12(1-r)^2\chi((1-r)/H),\qquad u^e=0 .
\]
Then $\Psi(1)=\Psi'(1)=\Omega^e(1)=0$ and $T\Psi(1)=1$.
We choose the support of $\Psi$ in $0\le1-r\le cH$ with
$c$ small enough so that $\theta=0$ there. On this collar, $\rho\lesssim b$,
$\kappa\asymp p$, $pH\le1$, $|\partial_r^j\Psi|\lesssim_j H^{2-j}$ and
\begin{align*}
 |T\Psi|+|\mathcal H\Psi|&\lesssim 1,
 & |T\mathcal H\Psi|&\lesssim H^{-2},\\
 L|\lambda-r^2|&\lesssim L(d+H+\epsilon\delta^{3/2})
             \lesssim \nu H^{-2},
 & LH^4&\le L\delta^3=\nu .
\end{align*}
Therefore, $|\mathcal P\Psi|\lesssim\nu H^{-2}$, where the curvature term
is $4L(n^2/\kappa^2)|\Psi|\lesssim LH^2$. Let
$J(r)=\int_{1-cH}^r\mathcal P\Psi(t)\,dt$ on the collar, extended
by zero to its left. Then
\[
 J'=\mathcal P\Psi,\qquad |J|\lesssim\nu H^{-1},\qquad
 B(J)\lesssim b\sqrt H\,\|J\|_\infty\lesssim\nu bH^{-1/2}.
\]

\emph{Step 2. The pressure of the lift.} For the pressure with the source $-4l\Psi$ and zero Neumann data, by Lemma~\ref{rw13:neumann} and $\kappa\le k$, the norm of the source in the equation for $u$ is at most $CL\|\Psi\|_s\lesssim LH^{5/2}$. The remaining wall flux is $i\nu$.
For the corresponding harmonic pressure $\pi^b$, the function $z=D_-\pi^b$ satisfies
\[
 \Delta_{n+1,l}z=0,\qquad
 z'(1)+(n+1+L^2/n)z(1)=(L^2/n)i\nu .
\]
Indeed, we eliminate $\pi^b(1)$ from $z=\partial_r\pi^b-n\pi^b/r$, $z'+(n+1)z/r=L^2\pi^b$
and $(\pi^b)'(1)=i\nu$.
Let $z=z(1)h_m$ with $m=n+1$, $\Delta_{m,l}h_m=0$ and $h_m(1)=1$.
Integrating by parts in $r\,dr$, we have
\[
 h_m'(1)=\int_0^1\big(|h_m'|^2+(m^2/r^2+L^2)|h_m|^2\big)r\,dr\ge0,
 \qquad
 |z(1)|=\frac{(L^2/n)\nu}{h_m'(1)+n+1+L^2/n}\le\nu.
\]
Let $e=z(1)\chi_1(p(1-r))$, where $\chi_1(0)=1$ and $\chi_1$ is supported in
$[0,1/2]$, so that $\|D_k e\|_s\lesssim\sqrt p\,|z(1)|$. The function
$z-e$ vanishes at the wall and satisfies $\Delta_{m,l}(z-e)=-\Delta_{m,l}e$. By the boundedness and
the coercivity of the weighted form, we get
\[
 c_s\|D_k(z-e)\|_s^2\le C_s\|D_k e\|_s\|D_k(z-e)\|_s,
 \qquad \|D_kz\|_s\lesssim_s \sqrt p\,\nu .
\]
Both contributions of the pressure are bounded by $C\nu bH^{-1/2}$, since
\[
 LH^{5/2}=\nu H^{-1/2}(H/\delta)^3,\qquad
 (H/\delta)^3\le(\delta/d)^{3/2}\le b,\qquad
 \sqrt p\,\nu\le\nu bH^{-1/2},
\]
where the last inequality follows from $pH\le qH\le b^2$.

\emph{Step 3. The norm of the lift.} In $\PoloidalGraph(\Psi)$, the term with the derivative of the vorticity is bounded by
$C\nu bH^{-1/2}$, the term with the vorticity by $C\nu q\sqrt H$, and the terms with $\Psi$ by $CAH^{3/2}(1+qH)$. For the last two, we use
\[
 qH\le b^2,\qquad
 \frac{AH^2}{\nu}
 =\frac{\sqrt p\,H^2}{\delta^{3/2}}
 =\sqrt{pH}\,(H/\delta)^{3/2}\le b .
\]
Here we used $H\le\delta$.
In particular, the estimate is uniform for $pd<1$, where
$d^{-1}$ can be larger than $p$. For the vorticity, we have
\[
 \frac{\nu d^{-1}\|T\Psi\|_s}{\nu bH^{-1/2}}
 \lesssim\frac{H}{bd}
 \le\frac{qH}{b}\lesssim b .
\]
For $d=\delta$, we have $q\delta=1+p\delta$, $b=1$ and $H\asymp
(p+\delta^{-1})^{-1}$. The term
$\nu\sqrt q\,|T\Psi(1)|$ is also bounded by $C\nu bH^{-1/2}$.

\emph{Step 4. The homogeneous solution.} Let $e=(\Psi,0,\pi^e)$ with
$\Delta_{n,l}\pi^e=-4l\Psi$ and $(\pi^e)'(1)=i\nu$. Let $a_e$ be
the auxiliary solution for the two sources
\[
 G_e=\mathcal P\Psi=J',\qquad Z_e=-iD_-\pi^e .
\]
In particular, the harmonic pressure with the wall flux $i\nu$ is
included in this source. We estimate it by the $Z_1$ term in $R_Z$,
\[
 B(\kappa D_-\pi^e)\lesssim\|\kappa D_-\pi^e\|_s
 \le\|kD_-\pi^e\|_s\le\|D_kD_-\pi^e\|_s .
\]
Here the first inequality uses that $\rho$ and the
Fourier multiplier are at most one and that $dy$ and $r^{1-2s}dr$ are equivalent on the
critical ring. Set $b_*=e-a_e$, including the pressure difference
$\pi_{b_*}=\pi^e-\pi_{a_e}$. Then
\begin{align*}
 \mathcal P\Phi_{b_*}
 &=G_e-\big(G_e-2\nu nT(u_{a_e}/r)\big)=-2\nu nT(u_{b_*}/r),\\
 P_m u_{b_*}&=-Z_e-iD_-\pi_{a_e}=iD_-\pi_{b_*},\\
 \pi_{b_*}'(1)&=i\nu,\qquad
 (\Phi_{b_*},W_{b_*},\Omega_{b_*})(1)=(0,1,0).
\end{align*}
Thus $b_*$ solves the homogeneous coupled system. By Lemma~\ref{rw13:auxiliary}
and the estimates above, we obtain
\[
 \mathcal N(b_*)\le\mathcal N(e)+\mathcal N(a_e)
 \lesssim \nu b H^{-1/2}.
\]
Here $\mathcal N$ is evaluated at the poloidal potential and the function $u$ of each field.
\end{proof}

\begin{theorem}[The no-slip resolvent in the transition strip]\label{rw13:coupling}
Let $c_0,\nu_0,\epsilon$ satisfy the smallness conditions of
Lemma~\ref{rw13:auxiliary}. Under \eqref{engv:strip}, including the case $\Im\lambda=0$, the regular no-slip solution of \eqref{engv:system} satisfies
\begin{equation}
 \PoloidalGraph(\Phi)+\SpinGraph(u)+\nu\sqrt q\,|W(1)|\le C(R_G+R_Z).
 \label{engv:coupled}
\end{equation}

The wall values of smooth forces can be arbitrary. The constant can be taken as
$C(1+C_b/c_b)C_a/(1-\eta_r)$ with the constants in
Lemmas~\ref{rw13:moment}--\ref{rw13:wallcost}.
\end{theorem}
\begin{proof}
\emph{Step 1. The correction.} Let $a$ be the auxiliary solution of Lemma~\ref{rw13:auxiliary} with the given force. We subtract $t_a b_*$ from $a$, where, by Lemma~\ref{rw13:moment},
\[
 t_a=\frac{\mathfrak w(W_a)}{\mathfrak w(W_{b_*})},\qquad
 \Phi'(1)=\Phi_a'(1)-t_a\Phi_{b_*}'(1)=0,\qquad
 |t_a|\le\frac{|\Phi_a'(1)|}{c_bH}.
\]
For the field $a-t_a b_*$, the three velocity traces vanish
by the formulas for $V(1)$ above, and $W(1)=-t_a$. Therefore,
\[
 \nu\sqrt q\,|W(1)|\le\frac1{c_b}\,
     \frac{\sqrt{qH}}{b}\,\Gamma|\Phi_a'(1)|
     \lesssim\Gamma|\Phi_a'(1)| ,
\]
where we used $qH\le b^2$. The pressure of the corrected field
satisfies $\pi'(1)=-i\nu t_a=i\nu W(1)$, as required by
\eqref{engv:system}.
By Lemma~\ref{rw13:wallcost}, we also have
\[
 |t_a|\,\mathcal N(\Phi_{b_*},u_{b_*})
 \le \frac{|\Phi_a'(1)|}{c_b H}C_b\nu b H^{-1/2}
 = (C_b/c_b)\Gamma|\Phi_a'(1)|.
\]

\emph{Step 2. The decomposition.} For the infimum in $\PoloidalGraph$, we
take admissible decompositions of $\Phi_a$ and $\Phi_{b_*}$ within
$\varepsilon$ of their infima, and let
\[
 \Phi_1=\Phi_{a,1}-t_a\Phi_{b_*,1},\qquad
 \Phi_2=\Phi_{a,2}-t_a\Phi_{b_*,2}.
\]
Then $\Phi_1(1)=\Phi_2(1)=0$ and $\operatorname{supp}\Phi_2\subset I$.
By the triangle inequality, the corresponding terms are at most the
infimum for $\Phi_a$ plus $|t_a|$ times the infimum for $\Phi_{b_*}$, up to
$(1+|t_a|)\varepsilon$. Letting
$\varepsilon\to0$ for a fixed mode and fixed $\nu$, and using the bound for
$|t_a|\mathcal N(b_*)$ and Lemma~\ref{rw13:auxiliary}, we obtain
\begin{align*}
 \mathcal N(\Phi,u)
 &\le \mathcal N(\Phi_a,u_a)+(C_b/c_b)\Gamma|\Phi_a'(1)|\\
 &\le (1+C_b/c_b)\big(E_{\mathrm{pol},a}+\SpinGraph(u_a)\big)
 \le \frac{C(1+C_b/c_b)C_a}{1-\eta_r}(R_G+R_Z).
\end{align*}
This proves \eqref{engv:coupled}.

\emph{Step 3. Existence and uniqueness.} For a fixed
mode, the no-slip Stokes operator has compact resolvent, and its bounded
lower-order perturbation is Fredholm of index zero. For the uniqueness, let $h$ solve the homogeneous no-slip problem, and let
$\sigma=(T\Phi_h)(1)$. The field $h-\sigma b_*$ has homogeneous
auxiliary wall data and zero force, so that $h=\sigma b_*$ by Lemma~\ref{rw13:auxiliary}.
Since $\Phi_h'(1)=0$, we get
$0=\sigma\Phi_{b_*}'(1)$, and $\sigma=0$ by Lemma~\ref{rw13:moment}. For fixed parameters the two weights in $B$ are bounded below by a
positive constant. Thus ordinary weighted $L^2$ approximation suffices
for $G_1,G_2/k,G_3,Z_1$. For $G_4,Z_2$ use the axis cutoff in the
proof for differentiable poloidal data. For $Z_3$ we also have to preserve
$\|Z_3''\|_*$. For $0<r<R<1$,
\[
 |Z_3'(r)|\le |Z_3'(R)|+
      \sqrt{\log(R/r)}\,\|Z_3''\|_{*,(0,R)} .
\]
Divide by $\sqrt{|\log r|}$ and let $r\downarrow0$, then $R\downarrow0$.
This gives $Z_3'(r)=o(\sqrt{|\log r|})$. In particular $Z_3$ has a
limit at zero, which vanishes because $Z_3/r\in L_s^2$.
Integration gives $Z_3(r)=o(r\sqrt{|\log r|})$.
Take $\xi_t=0$ for $r<t^2$, $\xi_t=1$ for $r>t$, with
$r|\xi_t'|+r^2|\xi_t''|\lesssim|\log t|^{-1}$, by using a smooth
cutoff in $\log r/\log t$. Then
\[
 \|\xi_t'Z_3'\|_*^2+\|\xi_t''Z_3\|_*^2
 \lesssim |\log t|^{-2}\int_{t^2}^t
 \left(|Z_3'|^2+|Z_3/r|^2\right)\frac{dr}{r}=o(1).
\]
Hence $\xi_t Z_3\to Z_3$ in both source norms. Smooth approximation
away from the axis places no restriction on the trace at $1$.
Applying the estimate to differences extends it to the stated
data. For fixed $\nu>0$, by the
resolvent identity, the limits from both sides of the real axis coincide.
\end{proof}

\begin{corollary}[Physical norms of the two differentiable sources]\label{rw13:physical}
Let
\[
 D_1=\|r^{-s}\nabla_lF\|_{2,n},\qquad D_2=\|\nabla_l^2F\|_{2,n}.
\]
For the natural pressure projection of Section~\ref{engfr:section},
the bounds for $(G_3,Z_2)$ and $(G_4,Z_3)$ in
Theorem~\ref{rw13:coupling} are, respectively,
$C\delta qD_1$ and $C\delta^{3/2}\sqrt p(D_2+qD_1)$.
\end{corollary}
\begin{proof}
By \eqref{engrec:data}, $G=-g$ and $Z=H_F$. The two projection
bounds used in Lemma~\ref{rw06:forces} follow from \eqref{engfr:weighted}
with $f=0$, $E=F$ and $(j,b)=(1,r^{-s}),(2,1)$.
Thus \eqref{engrec:strong} gives
\begin{align*}
 \|G/\kappa\|_s+\|D_kZ\|_s&\lesssim D_1,\\
 \|G'/\kappa\|_*+\|G/r\|_*+\|Z''\|_*&\lesssim D_2.
\end{align*}
For $(G_3,Z_2)=(G,Z)$ the first line suffices. For
$(G_4,Z_3)=(G,Z)$, since $\widetilde q=k+d^{-1}$,
\[
 \|\widetilde q G/\kappa\|_*
 \le\|G/r\|_*+d^{-1}\|G/\kappa\|_s
 \lesssim D_2+qD_1 .
\]
Substitution in $R_G+R_Z$ proves the result.
\end{proof}

For rough forces, the radial frequency in Section~\ref{engfr:section}
is dual to $Y=y/d$. Take the same cutoff $\theta_0(Y)$ and
$D_*=d/\delta$. With $K=dq$ the symbol there is $m(\eta/d)$.
For a localized entry $f(y)$, let $f_d(Y)=f(dY)$ and use the unitary
transform $\mathcal F_Y$ of that section. With the convention for
$\widehat f$ in the present section and $R=\sqrt{\Re\lambda}$ we have
\begin{align*}
 \mathcal F_Y f_d(\eta)&=\frac1{\sqrt{2\pi}\,d}\widehat f(\eta/d),\\
 (Rd)^{1/2}\|m(\eta/d)\mathcal F_Y f_d(\eta)\|_2
 &=\sqrt{R/(2\pi)}\,\|m\widehat f\|_2 .
\end{align*}
Here $R\asymp1$ uniformly. The wall weights agree since
$\nu/L=\delta^3$. Hence \eqref{engfr:mixed} and
Lemma~\ref{rw06:forces}, with $G_1=-a$, $G_2=-ca+irk^2F_r$
and $Z_1=Z$, give
\[
 B(G_1,G_2/k)+B(\kappa Z_1)\lesssim \mathcal B_{\ForcingSpace}(F).
\]
Since $k\le\widetilde q$, \eqref{engrec:lapgraph} and \eqref{engrec:ell}
give the corresponding velocity estimate on this mode,
\begin{align*}
 \nu\big(\mathcal B_{\ForcingSpace}(\nabla_l^2 V)
        +\|\nabla_l V\|_{\VelocitySpace_s}\big)
 &\lesssim\nu\mathcal B_{\ForcingSpace}(\Delta_lV)\\
 &\lesssim\PoloidalGraph(\Phi)+\SpinGraph(u)
 \lesssim\mathcal B_{\ForcingSpace}(F).
\end{align*}

\begin{remark}[A critical cutoff meeting the physical wall]\label{rw13:cutoff}
The separation of the critical cutoff from the wall is essential for
a bound of order $\delta$ with one derivative on the force. We give
an example for the axisymmetric swirl in
Proposition~\ref{rw14:Vphysical}. Fix $l=L>0$, $0<d<c_0$ and
$\lambda=1-d$. Write
\[
 x=1-r,\quad h_0=\sqrt{\nu/(Ld)},\quad \alpha=e^{-i\pi/4},
 \quad \mu=\alpha/h_0,\quad E=e^{-\mu x}.
\]
Take a smooth $\chi(x)$ equal to one near $x=0$, supported in a
fixed wall collar, and let a modified cutoff $\widetilde\theta$ equal
one on this collar. Set
\begin{align*}
 k_1^2&=r^{-2}+L^2,\qquad B_1=\partial_x^2-r^{-1}\partial_x-k_1^2,\\
 P&=-\nu B_1+iL(1-d-r^2),\qquad v=\chi(1-E),\qquad C=Pv .
\end{align*}
This is a no-slip swirl with zero pressure. Since $-\nu\mu^2=iLd$,
\begin{align*}
 C&=P\chi-P(\chi E),\\
 P(\chi E)&=E\big\{\chi[iL(1-r^2)-\nu\mu/r+\nu k_1^2]
           -\nu[\chi''-2\mu\chi'-\chi'/r]\big\}.
\end{align*}
Here primes denote $x$ derivatives. The term $P\chi$ is bounded in
$H^1$ and $|P(\chi E)|+h_0|\partial_x P(\chi E)|
\lesssim(x+h_0)e^{-cx/h_0}$. Hence $\|K D_{k_1} C\|_s\lesssim1$
for $K=1+Lr$ and $D_{k_1}=(\partial_r,k_1)$.

Extend $f_\nu(y)=\widetilde\theta K\nu B_1v$ by zero outside the disk,
where $y=r^2-1+d$. Put $g_\nu(t)=f_\nu(d-h_0t)$. Since
$x=h_0t/(1+r)$ and $\nu\|B_1\chi\|_{L^2(dy)}/\sqrt{h_0}=o(1)$,
dominated convergence for the exponential terms gives
\[
 g_\nu\longrightarrow iLd(1+L)e^{-\alpha t/2}\mathbf1_{\{t>0\}}
 \quad\text{in }L^2(\mathbb R).
\]
The transform of the limit is $iLd(1+L)/(\alpha/2+i\eta)$.
With $p=\sqrt{1+L^2}$, $q=p+d^{-1}$ and $m$ as above, we obtain
\begin{align*}
 \widehat f_\nu(\eta)&=h_0e^{-id\eta}\widehat g_\nu(-h_0\eta),\\
 \|m\widehat f_\nu\|_2
 &\ge\|\widehat f_\nu\|_{L^2(\eta<0)}
 =\sqrt{h_0}\,\|\widehat g_\nu\|_{L^2(\eta>0)}
 \gtrsim\nu^{1/4}.
\end{align*}
In contrast, $\delta(q/p)\|K D_{k_1}C\|_s=O(\nu^{1/3})$.
The cutoff $\theta_0(y/d)$ used here and in the next section
vanishes near $y=d$.
\end{remark}

\section[Axisymmetric modes]{Axisymmetric modes with nonzero axial frequency}
\label{engax:sec}

In this section, we fix a real nonzero axial frequency $l$ and the exponent $s$ of the radial weight, and we assume that
\[
 L=|l|\ge\ell_0,\qquad 0<\nu\le\nu_0(s,\ell_0),\qquad
 \nu L^2\le2,\qquad \tfrac12\le s<1,\qquad a=s-1 .
\]
The cylindrical components of an axisymmetric field are independent of $\theta$, and its Cartesian components contain only the angular orders $0,\pm1$. Let
\begin{align*}
 \|u\|_j^2&=\int_0^1|u(r)|^2r^{1-2j}\,dr,
 & B&=\AxisPoloidalOp=\partial_r^2+r^{-1}\partial_r-k^2,\\
 K&=1+Lr,\qquad p=(1+L^2)^{1/2},
 & k&=(r^{-2}+L^2)^{1/2},\qquad D_k=(\partial_r,k).
\end{align*}
All scalar solutions are regular at $r=0$. We denote by $B_D^{-1}$ the inverse of $B$ with zero Dirichlet data at $r=1$. The constants may depend on $s$, $\ell_0$ and the fixed cutoffs, and they are independent of $\nu$, $l$ and the time of observation.

\subsection{Meridional and swirl reduction}

\begin{lemma}[Meridional vorticity and swirl]\label{rw14:reduction}
Let $V=(i\psi,v,Z)$ be solenoidal with zero wall trace, and let $F=(A,C,H)$ be its body force, both in the cylindrical basis. Then the flat velocity equation is equivalent to
\begin{gather}
 lZ=-(\psi'+\psi/r),\quad \Phi=r\psi,\quad w=B\psi,\notag\\
 P w=il^2 A-l H',\quad P v=C,\quad
 P=\partial_t+il(1-r^2)-\nu B,\label{engax:sys}\\
 \psi(1)=\psi'(1)=v(1)=0 .\notag
\end{gather}
We measure the meridional and azimuthal forces, respectively, by
\[
 S=\|Lr(A,H)\|_s,\qquad S_c=\|KC\|_s .
\]
In particular, $H'$ is understood in the sense of distributions whenever $S<\infty$.
\end{lemma}

\begin{proof}
Let $B_0=\partial_r^2+r^{-1}\partial_r-L^2$, $W=1-r^2$ and
$P_0=\partial_t+ilW-\nu B_0$. In cylindrical components, the equations are
\begin{align*}
 P V_r+p'&=A,& Pv&=C,& P_0Z+W'V_r+ilp&=H,\\
 (rV_r)' +ilrZ&=0,&
 lZ'&=-\psi''-\psi'/r+\psi/r^2=-w-L^2\psi .
\end{align*}
Here the last identity follows from $lZ=-(\psi'+\psi/r)$ and $w=\psi''+\psi'/r-\psi/r^2-L^2\psi$. Therefore,
\[
 ilV_r-Z'=-l\psi+(w+L^2\psi)/l=w/l,\qquad (P_0Z)'=PZ'+ilW'Z ,
\]
where the second identity follows from $(B_0 Z)'=BZ'$. Subtracting the
derivative of the axial equation from $il$ times the radial equation and using $W'=-2r$, we obtain
\begin{align*}
 ilA-H'
 &= P(ilV_r-Z')-ilW' Z-(W'V_r)'\\
 &=l^{-1}Pw+2\{ilrZ+(rV_r)'\}=l^{-1}Pw ,
\end{align*}
where the last equality is the divergence condition. Thus, $Pw=il^2A-lH'$. The no-slip condition gives $\psi(1)=v(1)=0$ and
$\psi'(1)=-lZ(1)-\psi(1)=0$.

Conversely, let
$R_r=PV_r-A$ and $R_z=P_0Z+W'V_r-H$. Then
$ilR_r=R_z'$, so that $p=-R_z/(il)$ satisfies $p'=-R_r$.
For a smooth regular test function $g$ vanishing at the wall, integrating by parts, we get
\[
 \langle-lH',g\rangle_a
 =l\int_0^1 H\big(\bar g'+(1-2a)\bar g/r\big)r^{1-2a}\,dr,
 \qquad |\langle-lH',g\rangle_a|\lesssim S\|D_k g\|_a .
\]
Here the boundary terms vanish by $g(1)=0$ and $1-2a>0$, and the bound follows from $|g|/r\le k|g|$, $0<1-2a\le2$ and the Cauchy--Schwarz inequality, since $r^{1-2a}=r^2\,r^{1-2s}$. The formula extends by density in the indicated weighted norms of the force and of the test function.
\end{proof}

\subsection{The Dirichlet comparison and the no-slip corrector}

We use the time weight $e^{\gamma t}$ with $0\le\gamma\le c\sqrt{\nu L}$,
and let $z=-\gamma+i\omega=il(\lambda-1)$,
$\delta=(\nu/L)^{1/3}$, $\sigma=\Re\lambda$ and
$A_b=p+\delta^{-1}+\sqrt{|\omega|/\nu}$. In the stationary
estimates we allow either sign of $\gamma$, with
\[
 \gamma=l\Im\lambda,\qquad \omega=l(\sigma-1),\qquad
 |\gamma|\le c\sqrt{\nu L},\qquad
 L\delta=(\nu L^2)^{1/3}\le2^{1/3},\qquad p\delta\lesssim_{\ell_0}1 .
\]
Let $w_D$ be the Dirichlet solution of $P_z w_D=il^2 A-lH'$ with
$w_D(1)=0$, where $P_z=-\nu B+il(\lambda-r^2)$, and let
$\psi_D=B_D^{-1}w_D$ and $m=\psi_D'(1)$.
We define
\begin{gather*}
 R=\max\{(\nu/L)^{1/4},\sqrt{\min(1,\max(0,\sigma))}\},\qquad
 h=(\nu/(LR))^{1/3},\\ h_*=\min(h,L^{-1}),\qquad
 Q=\max(Rh,\nu L)=\frac\nu{Lh_*^2}.
\end{gather*}

\begin{lemma}[Dirichlet energy and wall-slope observation]\label{rw14:dirichlet}
For every $\omega\in\mathbb R$, we have
\begin{align}
 \nu(\|D_k w_D\|_a+h_*^{-1}\|w_D\|_a)&\le C S,\label{engax:weak}\\
 \sqrt{\nu L}\big[\|\sqrt K D_k\psi_D\|_a+
 (1+|\omega|)^{3/4}|m|\big]&\le C S .\label{engax:dual}
\end{align}
More generally, if $P_zu=f$ with $u(1)=0$ and $|j|<1$, then, choosing $c$ sufficiently small depending on $j$,
\[
 \nu\big(h_*^{-2}\|u\|_j+h_*^{-1}\|D_k u\|_j\big)\lesssim_j\|f\|_j .
\]
\end{lemma}

\begin{proof}
\emph{Step 1. The elliptic form.} We first take smooth sources
supported away from the axis. For regular $u$ with $u(1)=0$,
let $g=r^{-j}u$. The boundary
term $[r^{1-2j}u'\bar u]_0^1$ vanishes, since $u=O(r)$ at zero and $j<1$.
Integrating by parts and completing the square, we have
\begin{align*}
 -\Re(Bu,u)_j
 &=\|u'\|_j^2-2j\Re\int_0^1 u'\bar u\,r^{-2j}\,dr
           +\|u/r\|_j^2+L^2\|u\|_j^2\\
 &=\|g'\|_0^2+(1-j^2)\|u/r\|_j^2+L^2\|u\|_j^2
 \gtrsim_j\|D_k u\|_j^2 ,
\end{align*}
where we used $\|u'\|_j\le\|g'\|_0+|j|\|u/r\|_j$.

\emph{Step 2. Proof of \eqref{engax:weak}.} Let $U=\|w_D\|_a$ and $E=\|D_k w_D\|_a$. We take the inner product of the equation with
$w_D$ and with $\operatorname{sgn}(l)\chi w_D$, where
$|\chi|\le1$, $|\chi'|\lesssim h^{-1}$, $\chi(\sigma-r^2)\ge0$, and
$\chi$ is equal to the sign of $\sigma-r^2$ outside the transition band.
For $R>2h$, the band $I$ has width $O(h)$ around $r=R$, and by integrating $(r^{1-2a}|w_D|^2)'$ from $r=1$, where $w_D(1)=0$, we get
\[
 \int_I |w_D|^2 r^{1-2a}dr
 \lesssim h\|r^{1/2-a}w_D\|_2\,\|(r^{1/2-a}w_D)'\|_2
 \lesssim hUE .
\]
Here the two norms in the middle are taken with respect to $dr$.
For $R\le2h$, the band is $0<r<Ch$, and
$\int_0^{Ch}|w_D|^2r^{1-2a}dr\le C h^2E^2$.
Outside the band, $|\sigma-r^2|\gtrsim Rh$. If $\sigma\notin[0,1]$, we
use the constant sign and the same band at the endpoint.
The terms with the derivative of the weight in the imaginary part are bounded by
\[
 \nu\left|\Im\int_0^1 (\chi'-2a\chi/r)w_D'\overline{w_D}\,r^{1-2a}dr\right|
 \lesssim \nu h^{-1}EU+\nu E^2 .
\]
Since $LRh=\nu h^{-2}$, the real and imaginary parts give
\begin{align*}
 c_a\nu E^2&\le CS E+|\gamma| U^2,\\
 \nu h^{-2}U^2
 &\lesssim \nu h^{-1}EU+\nu E^2+S(E+h^{-1}U).
\end{align*}
By Young's inequality in the second line, we have
$\nu h^{-2}U^2\le C_a(\nu E^2+S^2/\nu)$.
Since $R\ge(\nu/L)^{1/4}$, we have $h\le(\nu/L)^{1/4}$ and
$C_a|\gamma|h^2/\nu\le C_a c$. We choose $C_a c\le c_a/2$,
substitute into the first line and use $LU\le E$ to obtain
$\nu(E+h_*^{-1}U)\lesssim S$.

For a source $f$ and the exponent
$j$, the inner products with the source are bounded by $\|f\|_j\|u\|_j$, and
the same calculation, with $L\|u\|_j\le\|D_k u\|_j$ if $h_*<h$,
gives $\nu(\|D_k u\|_j^2+h_*^{-2}\|u\|_j^2)\lesssim_j\|f\|_j\|u\|_j$, which proves the last estimate.

\emph{Step 3. The bound for $\psi_D$.} Let $b=r^{-a}\sqrt K$. If $g(1)=0$ and
$\|D_k g/b\|_0\le1$, then $|g(r)|\lesssim r^{-a}$ by the
one-dimensional trace estimate on an interval of length $c/k(r)$,
with extension by zero beyond the wall. Since $|g(r)|r^a\lesssim1$,
\[
 \left|\int_{|r^2-\sigma|<2Q} w_D\bar g\,r\,dr\right|
 \lesssim \|w_D\|_a\sqrt Q
 \lesssim S h_*\sqrt Q/\nu=S/\sqrt{\nu L}.
\]
Choose $\chi=0$ on $|r^2-\sigma|\le Q$ and $\chi=1$ on
$|r^2-\sigma|\ge2Q$, with $|\chi'|\lesssim r/Q$. For
$G=\chi g/\overline{il(\lambda-r^2)}$, integration by parts gives
\[
 |(w_D,\chi g)_0|
 \le |(il^2A-lH',G)_0|+\nu|(Bw_D,G)_0|
 \lesssim (S+\nu E)\|r^a D_kG\|_0 .
\]
With $t=r^2$, $L\|r^a D_kG\|_0$ is
at most
\[
 C\sup_{|t-\sigma|\ge Q}\frac{\sqrt{1+L\sqrt t}}{|t-\sigma|}
 +C\Big(\int_{0<t<1,\ |t-\sigma|\ge Q}
                   \frac{t\,dt}{|t-\sigma|^4}\Big)^{1/2}
 \lesssim\sqrt{L/\nu}.
\]
Indeed, $r\le R+\sqrt{|t-\sigma|}$, $Q^2\gtrsim(\nu/L)(1+LR+L\sqrt Q)$,
and the square root of the integral is $O(RQ^{-3/2}+Q^{-1})$.
Here $Q\ge\sqrt{\nu/L}$ and $Q\ge\nu L$ give $Q\ge\nu^{2/3}$, and
$Q^2\ge\nu R$ is the geometric mean of
$Q^3\ge(\nu/L)R^2$ and $Q\ge\nu L$.
Combining the two pieces and restoring the normalization gives
$|(w_D,g)_0|\lesssim S\|D_k g/b\|_0/\sqrt{\nu L}$.
For $g=b^2\psi_D$, we have $|(\log b)'|\le\sqrt{a^2+1/4}\,k$ and
\begin{align*}
 -\Re(w_D,g)_0
 &=\|(b\psi_D)'\|_0^2+\|k b\psi_D\|_0^2-\|b'\psi_D\|_0^2\\
 &\gtrsim\|bD_k\psi_D\|_0^2,\qquad
 \|D_k g/b\|_0\lesssim\|bD_k\psi_D\|_0 .
\end{align*}
This proves the first part of \eqref{engax:dual}.

\emph{Step 4. The wall slope.} Let $J=I_1(Lr)/I_1(L)$, so that $BJ=0$ and $J(1)=1$. Then
\[
 m=\big[r(\psi_D'J-\psi_DJ')\big]_0^1
 =\int_0^1 [(B\psi_D)J-\psi_D BJ]r\,dr=(w_D,J)_0 .
\]
Here we used $\psi_D(1)=0$ and that both functions vanish to the first order at the axis.
By the series and the asymptotic expansion of $I_1$, we have
$|r^aJ|\lesssim e^{-cp(1-r)}$, $\|r^a D_k J/\sqrt K\|_0\lesssim1$ and
$\|r^aD_k J\|_0\lesssim\sqrt p$. Let $d=|1-\sigma|$.

Fix a sufficiently large constant $D$ depending only on $\ell_0$.
For $Ld\le D$, let $\zeta$ be zero on $1-r\le\delta$ and one on
$1-r\ge2\delta$, with $|\zeta'|\lesssim\delta^{-1}$. Retain the
critical cutoff $\chi$ from Step~3. Then
\[
 |(w_D,(1-\zeta)J)_0|+|(w_D,\zeta(1-\chi)J)_0|
 \lesssim \delta^{3/2} E+\sqrt Q\,U
 \lesssim S/\sqrt{\nu L}.
\]
For $\zeta\chi J$ we use the quotient in Step~3. The additional term satisfies
\[
 \left\|\frac{r^a\zeta'\chi J}{il(\lambda-r^2)}\right\|_0
 \lesssim \frac{1}{L\sqrt\delta}
 \begin{cases}
 Q^{-1},&R>1/2,\\
 1,&R\le1/2
 \end{cases}
 \lesssim\frac1{\sqrt{\nu L}},
\]
since $Q\ge\delta R^{2/3}$ in the first case and
$|\sigma-r^2|\gtrsim1$ on $\operatorname{supp}\zeta'$ in the second.

For $Ld>D$, we have $d/\delta>D/2^{1/3}$. Put
$\eta=(\nu/(Ld))^{1/2}$. Then
$\eta/d=(\delta/d)^{3/2}$ and
$p\eta=(p/L)\sqrt{\nu L^2/(Ld)}$, so $\eta\ll\min(d,p^{-1})$.
Write $x=1-r$ and $\ell=\min(d,1)$. Take $\zeta=0$ on $x\le\eta$,
$\zeta=1$ on $x\ge2\eta$, with $|\zeta'|\lesssim\eta^{-1}$.
For $d<2$ take $\tau=1$ on $x<c\ell/2$ and $\tau=0$ on $x>c\ell$,
with $|\tau'|\lesssim\ell^{-1}$ and $c<1/4$. For $d\ge2$ take $\tau=1$.
On $\operatorname{supp}\tau$ we have $|\sigma-r^2|\ge d/2$. Split
\[
 m=(w_D,\tau(1-\zeta)J)_0+(w_D,\tau\zeta J)_0
        +(w_D,(1-\tau)J)_0 .
\]
Since $|w_D(1-x)|\lesssim\sqrt x\, E$ for $x\le2\eta$,
the first term is bounded by $C\eta^{3/2}S/\nu$. For the second,
put $G=\tau\zeta J/\overline{il(\lambda-r^2)}$. Differentiation gives
\begin{align*}
 Ld\,\|r^aD_kG\|_0
 &\lesssim\|r^aD_kJ\|_0+
   \|r^a J(|\zeta'|+|\tau'|+r\tau/d)\|_0\\
 &\lesssim\sqrt p+\eta^{-1/2}+\ell^{-1/2}\lesssim\eta^{-1/2}.
\end{align*}
Here $\|r\tau/d\|_0\lesssim\sqrt\ell/d$ for $d<2$ and
$\|r\tau/d\|_0\le1$ otherwise. As in Step~3,
\[
 |(w_D,\tau\zeta J)_0|\lesssim S\|r^a D_kG\|_0
 \lesssim\frac{S}{Ld\sqrt\eta}
 =\frac{S\eta^{3/2}}{\nu}.
\]
For $d<2$ the Bessel bounds above, restricted to $x\ge c\ell/2$, give
\[
 \|r^aD_k((1-\tau)J)/\sqrt K\|_0
 \lesssim(1+(p\ell)^{-1/2})e^{-c' p\ell}
 \lesssim e^{-c''pd}.
\]
Indeed, on $r\ge1/2$ we use $|J'|+kJ\lesssim p e^{-c'p x}$
and $K\asymp p$. On $r<1/2$ the series for $I_1$ and its large
argument bound give $|J'|+kJ\lesssim p^{5/2}e^{-c'p}$, and
$\int_0^{1/2}r^{1+2a}\,dr<\infty$. Apply the dual bound in Step~3
to $(1-\tau)J$. Since $|\omega|=Ld>D$, this proves
\[
 \sqrt{\nu L}(1+|\omega|)^{3/4}|m|
 \lesssim S\big[\nu^{1/4}\sqrt L+(Ld)^{3/4}e^{-c''pd}\big]
 \lesssim S .
\]

\emph{Step 5. Passage to the force space.} For fixed parameters,
$P_z$ on the angular harmonic of order one is a bounded potential
perturbation of the Dirichlet operator $-\nu B$. Its inverse problem
is Fredholm of index zero by compactness of the Dirichlet inverse
on $L^2(D)$. Kernel elements are smooth, and Step~2 with zero
source gives injectivity. The preceding calculations thus apply to
smooth approximations $(A_j,H_j)$ converging in the norm $S$.
By \eqref{engax:weak} the solutions are Cauchy in the norm
$\|D_k w_D\|_a$. By Step~3 the displacements are Cauchy in
$\|bD_k\psi_D\|_0$. On $1/2<r<1$, the identity
$\psi_D''=w_D-r^{-1}\psi_D'+k^2\psi_D$ gives convergence in $H^2$.
In particular the wall derivatives converge, and the moment formula
passes to the limit since
\[
 |(w_{D,j}-w_D,J)_0|\le\|w_{D,j}-w_D\|_a\|J\|_{-a}.
\]
The same approximation in $\|f\|_j$ proves the scalar estimate of
Step~2 for general $f$.
\end{proof}

Let $b_0$ be the regular solution of $P_z b_0=0$ with $b_0(1)=1$, and let $J(r)=I_1(Lr)/I_1(L)$ and $M_b=(b_0,J)_0$. On the Fourier line, let $h_b=A_b^{-1}$, and in the half-plane $\Re z\ge-c\sqrt{\nu L}$, let $a_b=(p+\delta^{-1}+\sqrt{|z|/\nu})^{-1}$.

\begin{lemma}[Viscous localization at the wall]\label{rw14:layers}
The regular solution of $P_z b_0=0$ with $b_0(1)=1$ satisfies
\begin{equation}
 \|(1-r)^j b_0\|_0+h_b\|(1-r)^jD_k b_0\|_0
       \lesssim h_b^{j+1/2},\qquad j=0,1.\label{engax:wallmom}
\end{equation}
On the same line, $\|(L+r^{-1})b_0\|_a\lesssim p\sqrt{h_b}$. In the half-plane $\Re z\ge-c\sqrt{\nu L}$, the same estimates hold with $a_b$ in place of $h_b$.
\end{lemma}

\begin{proof}
We apply the axisymmetric case of Proposition~\ref{rw11:laplace} with the
operator $\AxisPoloidalOp$, $N=1$ and the
exponent $s-1$. The solution is $b_0$, and the inverse length is
$A=a_b^{-1}$. On $r>1/2$, the two measures $r\,dr$ and $r^{1-2a}dr$
are comparable. By \eqref{engwo:mom} with $m=j$ and $p\le A$, we have
\[
 \|(1-r)^j b_0\|_{0,r>1/2}
   +A^{-1}\|(1-r)^j D_k b_0\|_{0,r>1/2}
 \lesssim A^{-j-1/2},\qquad j=0,1 .
\]
For the measure $r\,dr$ near the axis, let $\chi=1$ on
$r\le1/2$ and $\operatorname{supp}\chi\subset\{r<3/4\}$. We take the inner product of $P_z b_0=0$ with
$\chi^2 b_0$ in $r\,dr$. Since the wall term is zero and
$b_0=O(r)$ at the axis, we have
\[
 \nu\|D_k(\chi b_0)\|_0^2+\Re z\,\|\chi b_0\|_0^2
   =\nu\|\chi'b_0\|_0^2 .
\]
By $(\Re z)_-/\nu\le A^2$ and \eqref{engwo:mass} at $r=3/4$, we get
$\|D_k b_0\|_{0,r<1/2}\lesssim A^{1/2}e^{-cA}$, which proves
the estimate for $j=0,1$. By the bound for $k b_0$
in \eqref{engwo:mom} with $m=0$, we also have
$\|(L+r^{-1})b_0\|_a\le\sqrt2\|k b_0\|_a\lesssim p A^{-1/2}$.
Finally, $a_b\asymp h_b$ on the Fourier line by Proposition~\ref{rw11:laplace}.
\end{proof}

\begin{lemma}[Lower bound for the wall moment]\label{rw14:determinant}
There exist $c_1>0$ and $\nu_0>0$ such that the solution $b_0$ in Lemma~\ref{rw14:layers} satisfies
\[
 |M_b|=\left|\int_0^1J(r)b_0(r)r\,dr\right|\ge c_1 a_b
 \qquad(\Re z\ge-c\sqrt{\nu L}).
\]
\end{lemma}

\begin{proof}
Let $v=B_D^{-1}b_0$. By $BJ=0$, $J(1)=1$, $v(1)=0$ and
Green's identity, we have
\[
 M_b=\int_0^1[(Bv)J-v(BJ)]r\,dr
     =[r(v'J-vJ')]_0^1=v'(1),
\]
where the boundary term at $0$ vanishes since $v,J=O(r)$ and $v',J'=O(1)$.
By the first estimate in \eqref{engwo:mass},
$|M_b|\asymp a_b$ in the half-plane.
\end{proof}

\Needspace{8\baselineskip}
\begin{corollary}[No-slip reconstruction on the frequency line]\label{rw14:noslip}
Let $P_z w=il^2A-lH'$ and $\psi=B_D^{-1}w$ with $\psi'(1)=0$. Then
\begin{align*}
 &(\nu L)^{1/4}\|w\|_a+\sqrt\nu\|(L+r^{-1})w\|_a
       +\nu^{5/6}L^{2/3}\|w'\|_a\\
 &\hspace{28mm}+\sqrt L\|\sqrt K D_k\psi\|_a\lesssim S/\sqrt\nu .
\end{align*}
The wall trace satisfies
\begin{equation}
 \nu\sqrt p\,|w(1)|\le CS .\label{engax:wall}
\end{equation}
\end{corollary}

\begin{proof}
\emph{Step 1. The correction.} For a scalar function $f$, let $\mathcal M(f)=(f,J)_0$.
As in the proof of Lemma~\ref{rw14:determinant}, we have
$(B_D^{-1}f)'(1)=\mathcal M(f)$. Since $w_D(1)=0$ and $b_0(1)=1$, we
write $w=w_D+c b_0$, where $c$ is determined by
\[
 0=\psi'(1)=m+c M_b,\qquad w(1)=c=-m/M_b.
\]
We also have $\Delta_l(r\psi)=rB\psi+2(\psi'+\psi/r)$, so that
$(\Delta_l\Phi)(1)=w(1)$.

Let $v_b=B_D^{-1}b_0$. By Lemmas~\ref{rw14:layers}
and~\ref{rw14:determinant} and the elliptic bound in \eqref{engwo:inner},
we have
\begin{align*}
 \|b_0/M_b\|_a &\lesssim A_b^{1/2},
 & \|(L+r^{-1})b_0/M_b\|_a &\lesssim pA_b^{1/2},\\
 \|b_0'/M_b\|_a &\lesssim A_b^{3/2},
 & \|\sqrt K D_k v_b/M_b\|_a &\lesssim\sqrt{p/A_b}.
\end{align*}

\emph{Step 2. Comparison with the slope.} To use \eqref{engax:dual}, let
$\mu=\nu L^2$ and $B_0=\sqrt\nu A_b$. Then
\[
 B_0=(p/L)\sqrt\mu+\mu^{1/6}+|\omega|^{1/2}
 \lesssim_{\ell_0}(1+|\omega|)^{1/2},
\]
since $\mu\le2$ and $1\le p/L\le\sqrt{1+\ell_0^{-2}}$.
The coefficients of the trace and of the first two norms satisfy
\begin{align*}
 \frac{\nu\sqrt p\, A_b}{\sqrt{\nu L}}
    &=\sqrt{p/L}\,B_0,\\
 \frac{(\nu L)^{1/4} A_b^{1/2}}{\sqrt L}
    &=L^{-1/4}B_0^{1/2},\qquad
 \frac{\sqrt\nu p A_b^{1/2}}{\sqrt L}
    =(p/L)\mu^{1/4}B_0^{1/2}.
\end{align*}
For the derivative of the vorticity and the elliptic gradient, we have
\[
 \frac{\nu^{5/6}L^{2/3} A_b^{3/2}}{\sqrt L}
       =\mu^{1/12}B_0^{3/2},\qquad
 \frac{\sqrt{Lp} A_b^{-1/2}}{\sqrt L}=\sqrt{p/A_b}\le1 .
\]
All five quotients are $O_{\ell_0}((1+|\omega|)^{3/4})$.
Therefore, by \eqref{engax:dual}, $\nu\sqrt p\,|w(1)|\le CS$, and
the four norms of the correction are bounded by $CS/\sqrt\nu$.
For $w_D$, we use \eqref{engax:weak}--\eqref{engax:dual},
$(\nu L)^{1/4}h_*\le\sqrt\nu$ and
$\nu^{5/6}L^{2/3}/\sqrt\nu=\mu^{1/3}\le2^{1/3}$.
\end{proof}

\begin{lemma}[Stationary swirl estimate]\label{rw14:swirlzero}
Let $j=s$ or $j=s-1$, and let $v$ be regular at the axis with $v(1)=0$. Then
\begin{equation}
 \nu\|Bv\|_j+\sqrt{\nu L}\|v\|_j\le C_s\|P_zv\|_j.
 \label{engax:swirl}
\end{equation}

\end{lemma}

\begin{proof}
\emph{Step 1. The bound for $rv$.} We first assume that $\lambda$ is real. By the imaginary part of the inner product with $v$, we have
\[
\|rv\|_j\lesssim R\|v\|_j+
(L^{-1}\|P_zv\|_j\|v\|_j)^{1/2} ,
\]
where we use $r\le1$ if $\sigma>1$. Indeed, the imaginary part of the diffusion term is at most
$C\nu\|D_k v\|_j^2$, which is bounded by $C\|P_zv\|_j\|v\|_j$ by the real part.
Since $LRh^3=\nu$ and $h^2\le\sqrt{\nu/L}$, by Lemma~\ref{rw14:dirichlet}, we get $\nu L\|rv\|_j\|D_k v\|_j\lesssim\|P_zv\|_j^2$.

\emph{Step 2. The second derivative.} Let $u=v/r$, $m=3-2j$,
$T_m=-\partial_r^2-mr^{-1}\partial_r+L^2$ and $T_m^0=T_m-L^2$. We take the inner product with $T_m u$
in the measure $r^m\,dr$, which is also used in the next displays.
Since $v=O(r)$ is regular, $u'=O(r)$ at zero. Using
\[
 2\Re\int_0^1 r^{m-1}u''\overline{u'}\,dr
 =|u'(1)|^2-(m-1)\|u'/r\|_m^2,
\]
expanding the product and completing the square, we obtain
\begin{align*}
 \Re(T_3^0u,T_m^0u)_m
 &=\|u''\|_m^2+(m+3)\Re(u'',u'/r)_m+3m\|u'/r\|_m^2\\
 &=\|u''+(m-1)u'/(2r)\|_m^2
    +\tfrac14(7-m)(m+1)\|u'/r\|_m^2+2|u'(1)|^2 .
\end{align*}
For the coefficient of $L^2$, integrating by parts again and using $u(1)=0$, we have
\[
 \Re(T_3^0u,u)_m+\Re(u,T_m^0u)_m
 =2\|u'\|_m^2+\tfrac12(3-m)(m-1)\|u/r\|_m^2 .
\]
Here $1<m\le4$. Integrating $(r^{m-1}|u|^2)'$, we get
$(m-1)\|u/r\|_m\le2\|u'\|_m$, so that the last expression is at least
$\min\{2,4/(m-1)\}\|u'\|_m^2$.
Thus $\Re(T_3u,T_m u)_m\gtrsim_j
\|T_3u\|_m^2+\|T_m u\|_m^2$. For real $\lambda$, integration by parts gives
\begin{align*}
 |\Re(il(\lambda-r^2)u,T_m u)_m|
 &=|\Re(-2ilru,u')_m|
 \lesssim L\|rv\|_j\|D_k v\|_j,\\
 \nu^2\big(\|Bv\|_j^2+\|T_m u\|_m^2\big)
 &\lesssim_j \nu\|P_zv\|_j\|T_m u\|_m+\nu L\|rv\|_j\|D_k v\|_j .
\end{align*}
Here $-Bv=rT_3u$. Young's inequality and Step~1 give the desired
bound for $\nu\|Bv\|_j$. Also $\nu h_*^{-2}\ge\sqrt{\nu L}$.
For complex $\lambda$, the real-axis estimate has right-hand side
$C_s(\|P_zv\|_j+|\gamma|\|v\|_j)$. We take $C_s c\le1/2$ and absorb
the second term. Adding the estimates with $j=s,s-1$ and coefficients
$1,L$ gives the estimate with weight $K$.
\end{proof}

\subsection{The critical radius near the wall}

We first consider the critical radii near the wall (regions IV and V). In regions II and III, which are treated below, the critical set and the wall are separated by a fixed collar.

For $\sigma\ge1-\delta$, let $q_0=\delta+(\sigma-1)_+$,
$h_0=(p+\sqrt{Lq_0/\nu})^{-1}\lesssim\delta$,
$f=il^2 A-lH'$ and $D_0=(\partial_r,L,r^{-1})$. In this region
\[
 \delta+|1-\sigma|\asymp q_0,\qquad
 \sqrt{|\gamma|/\nu}\le\sqrt c\,\delta^{-3/4},\qquad
 a_b^{-1}\asymp A_b\asymp p+\sqrt{Lq_0/\nu}=h_0^{-1}.
\]
In particular $|M_b|\gtrsim h_0$ by Lemma~\ref{rw14:determinant}.

\begin{lemma}[Wall and exterior spectrum, region IV]\label{rw14:IVwall}
Let $\sigma\ge1-\delta$ and $|l\Im\lambda|\le c\sqrt{\nu L}$. The regular no-slip solution of the resolvent form of \eqref{engax:sys} satisfies
\begin{align}
 \nu\|D_0(rw)\|_s+\nu h_0^{-1/2}|w(1)|
 +\sqrt\nu L\|D_0\Phi\|_s+L\sqrt{\delta p}\|\Phi\|_s
 &\lesssim \min(S,\sqrt{\delta/p}\,\|f\|_s),\label{engax:IV}\\
 \nu\|KBv\|_s&\lesssim
 \min(\|KC\|_s,\sqrt{\delta p}\,\|D_k C\|_s).
 \label{engax:IVsw}
\end{align}
\end{lemma}

\begin{lemma}[Dirichlet vorticity and its Bessel moment in region IV]\label{der:iv-dirichlet}
Under the assumptions of Lemma~\ref{rw14:IVwall}, $w_D$ and $m=\psi_D'(1)$ satisfy
\begin{align*}
 \nu\big(\|D_k w_D\|_a+h_0^{-1}\|w_D\|_a\big)
  &\lesssim \min\{S,h_0\|f\|_a\},\\
 \nu h_0^{-3/2}|m|
  &\lesssim \min\{S,\sqrt{h_0/p}\,\|f\|_a\}.
\end{align*}
\end{lemma}
\begin{proof}
\emph{Step 1. The first estimate.} Write $E=\|D_k w_D\|_a$,
$U=\|w_D\|_a$ and $F_*=\min(SE,\|f\|_a U)$.
If $\sigma\ge1+\delta$, then $\sigma-r^2\ge q_0/2$.
Taking the real and imaginary parts and retaining the imaginary part
of the weighted diffusion, we get
\[
 c_a\nu E^2\le C F_*+|\gamma|U^2,\qquad
 Lq_0 U^2\lesssim F_*+\nu E^2 .
\]
Since $|\gamma|/(Lq_0)\le c\sqrt\delta$, the last term in the first
inequality is absorbed after substitution. As $pU\le E$, this yields
$\nu(E^2+h_0^{-2}U^2)\lesssim F_*$. If
$1-\delta\le\sigma\le1+\delta$, then $R\asymp1$,
$h_*^{-1}\asymp p+\delta^{-1}\asymp h_0^{-1}$, and we use
Lemma~\ref{rw14:dirichlet}. This proves both bounds.

\emph{Step 2. The second estimate.} Suppose $ph_0<1/4$ and set
$x=1-r$. We multiply $J$ by a cutoff which is zero for $x\le4h_0$
and one for $x\ge8h_0$, with derivative bounded by $C/h_0$.
Indeed, if $1-\delta\le\sigma\le1+\delta$, then
\[
 h_0=(1-ph_0)\sqrt{\nu/(Lq_0)}
 \ge 3\delta/(4\sqrt2),\qquad
 \sigma-r^2\ge x-\delta\gtrsim x+q_0\quad(x\ge4h_0).
\]
For $\sigma>1+\delta$ the same lower bound holds on the entire disk.
We divide the retained function by the potential. The removed part is bounded by $Ch_0^{3/2}\|D_k w_D\|_a$, and the first-order dual norm of the quotient is at most
\[
C L^{-1}\big(\sqrt p/q_0+(q_0\sqrt{h_0})^{-1}
+q_0^{-3/2}\big)\lesssim h_0^{3/2}/\nu\qquad(ph_0<1/4).
\]
Here $h_0\le\delta\le q_0$ and
$Lq_0 h_0^2=\nu(1-ph_0)^2\asymp\nu$. Testing against the quotient
thus gives $|m|\lesssim h_0^{3/2}S/\nu$.
If $ph_0\ge1/4$, we instead use
$|(w_D,J)_0|\lesssim p^{-1/2}U\lesssim h_0^{3/2}S/\nu$.
For the source $f$, by $\|r^aJ\|_0\lesssim p^{-1/2}$ and the first estimate, we have
\[
 \nu h_0^{-3/2}|m|
 \le\nu h_0^{-3/2}\|w_D\|_a\|r^aJ\|_0
 \lesssim \sqrt{h_0/p}\,\|f\|_a .
\]
\end{proof}

\begin{proof}[Proof of Lemma~\ref{rw14:IVwall}]
\emph{Step 1. The bound for $\psi_D$ by $S$.} Let $g=(B_D^{*,a})^{-1}z$ with
$\|z\|_a=1$. On the wall annulus, we have
$|g'|\lesssim p^{-1/2}$ and $|g|\lesssim(1-r)p^{-1/2}$. Indeed,
the adjoint energy gives $\|D_k g\|_a\lesssim p^{-1}$, and the
equation gives $\|g''\|_2\lesssim1$ there. In the collar $1-r<C\delta$, we estimate the inner product of
$w_D$ with $g$ directly, and elsewhere, we divide $g$ by the potential. By the two pointwise
bounds and $\int_0^1(\WallDistance+\delta)^{-2}d\WallDistance\le\delta^{-1}$,
the derivative of the quotient with the cutoff has norm at most $C/(L\sqrt{\delta p})$.
In the collar, we have
\[
 \|w_D\|_a\Big(\int_0^{C\delta}\WallDistance^2p^{-1}\,d\WallDistance\Big)^{1/2}
 \lesssim \frac{h_0\delta^{3/2}}{\nu\sqrt p}\,S
 \le \frac{S}{L\sqrt{\delta p}},
\]
since $h_0\lesssim\delta$ and $L\delta^3=\nu$. Outside the collar, with $V_s=il(\lambda-r^2)$, the squared norm of the term with $(1/\bar V_s)'$ on the wall annulus is at most
$C(L^2p)^{-1}\int_{C\delta}^{1/2} \WallDistance^2(\WallDistance+\delta)^{-4}d\WallDistance
\le C/(L^2p\delta)$, and the term with $g'$ satisfies the same bound. By duality and the elliptic energy, we obtain
\begin{align*}
 \|\psi_D\|_a&\lesssim S/(L\sqrt{\delta p}),\\
 \nu L^2\|D_k\psi_D\|_a^2
 &\lesssim\nu L^2\|w_D\|_a\|\psi_D\|_a
 \lesssim \frac{L h_0}{\sqrt{p\delta}}S^2\lesssim S^2 ,
\end{align*}
where we used $p\delta\lesssim1$.

\emph{Step 2. The bound for $\psi_D$ by $f$.}
By \eqref{engax:swirl} with $j=a$ and Lemma~\ref{der:iv-dirichlet},
\begin{align*}
 L\|(\sigma-r^2)w_D\|_a
 &\le \|f\|_a+\nu\|Bw_D\|_a\lesssim\|f\|_a,\\
 Lq_0\|w_D\|_a&\le\nu h_0^{-2}\|w_D\|_a\lesssim\|f\|_a .
\end{align*}
Since $1-r\le|\sigma-r^2|+q_0$, elliptic coercivity and Hardy's
inequality at the wall give
\[
 \|D_k\psi_D\|_a^2
 \lesssim\|(1-r)w_D\|_a\|\psi_D/(1-r)\|_a
 \lesssim L^{-1}\|f\|_a\|D_k\psi_D\|_a .
\]
Now $p\|\psi_D\|_a\le\|D_k\psi_D\|_a$,
$\sqrt\nu/\sqrt{\delta/p}=\delta\sqrt{Lp}\lesssim1$
and $h_0\le\delta\lesssim\sqrt{\delta/p}$.

\emph{Step 3. The no-slip correction.} By the same pointwise bounds for $g$ and \eqref{engax:wallmom}, we have $\|D_k B_D^{-1}b_0\|_a\lesssim h_0^{3/2}$
and $\|B_D^{-1}b_0\|_a\lesssim h_0^2/\sqrt p$, where the
$L^1$ norm of $(1-r)b_0$ on the wall annulus is bounded by
$C\int_0^{1/2}x e^{-cx/h_0}dx\lesssim h_0^2$ by \eqref{engwo:mass}.
On the inner disk the same estimate gives exponential smallness.
Moreover, $\|D_0(r\psi)\|_s\lesssim\|D_k\psi\|_a$, $|M_b|\gtrsim h_0$ and $\Phi=r(\psi_D-mB_D^{-1}b_0/M_b)$.
Compared with $\nu h_0^{-3/2}|m|$, the coefficients of the two norms of $mB_D^{-1}b_0/M_b$ in \eqref{engax:IV} are, respectively,
\[
 \frac{\sqrt\nu Lh_0^{3/2}/h_0}{\nu h_0^{-3/2}}
 =\frac{Lh_0^2}{\sqrt\nu}\lesssim(\nu L^2)^{1/6},\qquad
 \frac{L\sqrt{\delta p}\, h_0^2/(h_0\sqrt p)}{\nu h_0^{-3/2}}
 =\frac{L\sqrt\delta\, h_0^{5/2}}{\nu}\lesssim1 .
\]
The wall trace satisfies $\nu h_0^{-1/2}|m/M_b|\lesssim\nu h_0^{-3/2}|m|$, and
the gradient of the vorticity satisfies the same bound by \eqref{engax:wallmom}.
By Lemma~\ref{der:iv-dirichlet} and $h_0\lesssim\delta$, we obtain \eqref{engax:IV}.

\emph{Step 4. The swirl.} The first estimate in \eqref{engax:IVsw} follows from \eqref{engax:swirl}, and
it implies the second if $p\delta\gtrsim1$, since $K\lesssim k$.
If $p\delta$ is small, we split $C$ at a fixed inner radius. On the inner disk, we mollify
$C(r)e^{i\theta}$ at the scale
$h_i=\sqrt{\nu/L}$ and divide by the potential. With the
weight $r^{-2s}$, the first-order error is at most
$Ch_i\|D_k C\|_s$, and the second derivatives of the mollified function are at most $Ch_i^{-1}\|D_k C\|_s$. Both
follow from the fundamental theorem of calculus
and the boundedness of the maximal operator on the disk for
the $A_2$ weight. Therefore, the residual and the diffusion of the quotient are bounded by $C p h_i\|D_k C\|_s\lesssim\sqrt{p\delta}\|D_k C\|_s$.

On the wall annulus, let $C^\sharp$ be the mollification of $C$ at the scale $\delta$
after even reflection across the wall, and let
$N=\|D_k C\|_s$ and $\WallDistance=1-r$. Then
\[
 \|C^\sharp\|_\infty\lesssim p^{-1/2}N,\quad
 \|(C^\sharp)'\|_2+\delta\|(C^\sharp)''\|_2\lesssim N,\quad
 \|C-C^\sharp\|_2\lesssim\delta N .
\]
Let $v_0=C^\sharp b$, where $b$ is $[il(\lambda-r^2)]^{-1}$
with a cutoff to $\WallDistance>C\delta$. There, we have
$|\partial_r^j b|\lesssim L^{-1}(\WallDistance+\delta)^{-j-1}$ for $0\le j\le2$.
Since $K\lesssim p$ on the annulus, we get
\begin{align*}
 \|K C^\sharp\|_{L^2(\WallDistance<C'\delta)}
 &\lesssim p\sqrt\delta\,p^{-1/2}N=\sqrt{p\delta}\,N,\\
 \nu\|K b'' C^\sharp\|_2
 &\lesssim (\nu/L)p^{1/2}
       \Big(\int_0^1(\WallDistance+\delta)^{-6}d\WallDistance\Big)^{1/2} N
 \lesssim\sqrt{p\delta}\,N ,
\end{align*}
where we used $\nu/L=\delta^3$. The terms with derivatives of $C^\sharp$ satisfy
$\nu\|K(b(C^\sharp)''+2b'(C^\sharp)')\|_2\lesssim p\delta N$, and
the term $L^2 b C^\sharp$ contributes at most
$C\sqrt{p\delta}(\nu L/\delta)N\lesssim\sqrt{p\delta}N$.
The terms with $r^{-1}$ and $r^{-2}$ satisfy the same bound, since these coefficients are bounded on the annulus.
Applying the first estimate to the residual, we obtain \eqref{engax:IVsw}.
\end{proof}

\begin{remark}[The derivative weight in region IV]
Let $L$ be fixed, $\lambda=1$, $h_i=(\nu/L)^{1/2}$, $v=g(r/h_i)$ with a nonzero $g\in C_c^\infty(1,2)$, and $C=P_zv$. On the support of $v$, $\nu h_i^{-2}=L$, so that
\[
 \frac{\nu\|KBv\|_s}{\sqrt{p\delta}\,\|D_k C\|_0}
   \gtrsim_L \frac{h_i^{1-s}}{h_i^{1/3}}
   =h_i^{2/3-s}.
\]
Therefore, the second estimate in \eqref{engax:IVsw} requires the weight on $D_k C$ if $s>2/3$.
\end{remark}

Let $\delta\le d=1-\sigma\le c_0$,
$q=p+d^{-1}$, $h=(\delta^3/d)^{1/2}$, $\beta=\min(1,(q\delta)^{3/4})$ and
$\Gamma=\nu\beta h^{-3/2}$.
In $y=r^2-\sigma$, let
\[
 \mathcal B_j(g)=\|\rho(1-\theta)g\|_j+
   \|m\widehat{\theta g}\|_2,\qquad
 m(\eta)=q\big(q^2+\min(\delta^{-1},
             (\operatorname{sgn}(l)\eta)_+)^2\big)^{-1/2}.
\]
Here $\theta$ is the smooth cutoff supported in $|y|<d/3$ and equal to one
on $|y|\le d/4$, and
$\rho=\min(1,(q/\delta^3)^{1/4}(1-r+\sqrt{\delta^3 q}))$, so that
$\rho(1)=\beta$ and $\rho\asymp1$ on $\operatorname{supp}\theta$.
Let $S_V=\mathcal B_s(Lr(A,H))$, $N_f=\|f'\|_0+\|f/r\|_0+q\|f\|_s$,
$R_0=\delta q\|f\|_s/L$ and $R_1=\delta^{3/2}N_f/\sqrt L$.

Here $m$ denotes the wall moment and $m(\eta)$ the Fourier symbol.
The wall thickness $h$ in region V differs from the critical length
in Lemma~\ref{rw14:dirichlet}. Set $t=q\delta$, $u=\delta/d$ and
$a_0=\min(1,t)$. Then
\begin{align*}
 0<u\le a_0,\quad t=p\delta+u\lesssim1,\quad
 h=\delta\sqrt u,\quad Ldh^2&=\nu,\quad
 a_b^{-1}\asymp p+\delta^{-1}+h^{-1}\asymp h^{-1},\\
 qh=t\sqrt u\lesssim\beta^2,\qquad
 \frac{\Gamma}{L}=\beta d\sqrt h&\le\delta^{3/2}(qd)^{3/4},
 \qquad\frac{\beta}{a_0}\sqrt{h/d}=\frac{\beta}{a_0}u^{3/4}\le1 .
\end{align*}
Indeed, $\beta=a_0^{3/4}$. Also, writing $x=1-r$, we have
\[
 \rho=\min(1,\beta+qx/\beta),\quad
 \int_0^{c/q}\rho^{-2}\,dx
 \le\frac cq+\int_0^\infty(\beta+qx/\beta)^{-2}\,dx=\frac{c+1}{q}.
\]
These bounds include $t\ge1$, where $\beta=\rho=1$.

\begin{lemma}[Dirichlet comparison in the transition region]\label{rw14:Vbody}
Let $w_D$ be the solution of $P_z w_D=f$ with $w_D(1)=0$ in region V, and let $\psi_D=B_D^{-1}w_D$. If $S_V<\infty$, then $\psi_D=\psi_{1,D}+\psi_{2,D}$, where $\psi_{2,D}$ is supported in $|y|<(1/3+1/8)d$, and
\begin{align*}
 \nu\{\mathcal B_a(w_D')+\|(k+d^{-1})w_D\|_a\}&\lesssim S_V,\\
 \sqrt{\nu Lp}\big(\|D_k\psi_{1,D}\|_a+q\|\psi_{1,D}\|_a\big)
        +Lq\delta\|\psi_{2,D}\|_a&\lesssim S_V.
\end{align*}
For the separate estimates in terms of $R_0$ and $R_1$, no decomposition is needed. We have
\[
 \nu(\|D_k w_D\|_0+\delta^{-1}\|w_D\|_0)
    +\sqrt\nu L(\|D_k\psi_D\|_0+q\|\psi_D\|_0)\lesssim\min(R_0,R_1).
\]
\end{lemma}

\begin{proof}
\emph{Step 1. The vorticity for divergence data.}
Since $m(\eta),\rho\gtrsim a_0$ and $h_*\lesssim\delta$,
\eqref{engax:weak} gives
\[
 \nu\|D_k w_D\|_a+S\lesssim S_V/a_0,\qquad
 \nu q\|w_D\|_a\lesssim (t/a_0) S_V\lesssim S_V .
\]
For $t\ge1$ these estimates suffice. Let $t<1$ and put
$\rho_\epsilon=\min(1,\beta+\epsilon qx/\beta)\asymp_\epsilon\rho$,
$D_1=\rho_\epsilon(1-\theta)$. In the exterior test of
Lemma~\ref{rw12:mixed} the coefficient of $\|w_D/r\|_a^2$ is
$1-a^2>0$ after completing the square. The divergence source produces
the additional factor $(1-2a)/r=O(k)$. The two cutoff errors satisfy
\[
 \nu|\rho_\epsilon'/\rho_\epsilon|^2
 \le\epsilon^2\nu q^2/\beta^4\lesssim\epsilon^2Ld,\qquad
 \nu d^{-2}\|w_D\|_a^2\lesssim S_V^2/\nu .
\]
We choose $\epsilon$ small enough to absorb the first error into the
positive $Ld\|D_1w_D\|_a^2$ term. Thus
$\nu\|D_1D_k w_D\|_a\lesssim S_V$, which controls $kw_D$ near the axis.

Write $M$ for the multiplier with symbol $m(\eta)$.
On the critical annulus,
$B=4\partial_y((\sigma+y)\partial_y)-k^2$.
For $v=\theta w_D$ the error in freezing the principal part is
$4\nu\partial_y(yv_y)$. Since
$m(\eta)/m(\xi)\le1+|\eta-\xi|/q$ and $qd\ge1$,
\[
 \nu\|M(yv_y)\|_2\lesssim d\nu\|Mv_y\|_2,\qquad
 \nu(d^{-1}+\delta d^{-2}+\delta p^2)\|w_D\|_a\lesssim S_V .
\]
The remaining cutoff error is bounded by
$C\nu(\delta/d)\|D_k w_D\|_a\lesssim S_V$, as $\delta/d\le a_0$.
The frozen estimate in the proof of \eqref{engvp:mixed} gives
$\nu\|Mv_y\|_2\le CS_V+C d\nu\|Mv_y\|_2$.
Taking $C c_0\le1/2$ yields the first assertion.

\emph{Step 2. The decomposition for divergence data.} If $p\delta\ge1$, take $\psi_{2,D}=0$. Since $q\le2p$, elliptic
coercivity gives
\[
 \sqrt{\nu Lp}\big(\|D_k\psi_D\|_a+q\|\psi_D\|_a\big)
 \lesssim \sqrt{\nu Lp}\,p^{-1}\|w_D\|_a
 \lesssim (p\delta)^{-3/2}S_V .
\]
Suppose henceforth that $p\delta<1$ in the weak estimate.
To bound the elliptic gradient, take $g(1)=0$ with $\|D_k g\|_a\le1$.
For $q\|\psi_{1,D}\|_a$ use $g=q(B_D^{*,a})^{-1}z$, $\|z\|_a=1$.
The second test satisfies $\|D_k g\|_a\lesssim q/p$ and
$|g(r)|\lesssim(q/\sqrt p)\min(1-r,p^{-1})$ on the outer annulus.

We first bound the part $(1-\theta)w_D$. Put $x=1-r$ and
$V_s=il(\lambda-r^2)$.
On the support of $1-\theta$, $|V_s|\gtrsim L(d+x)$.
Test the vorticity equation against $(1-\theta)g/\bar V_s$.
Terms in which the derivative falls on $\theta$ use
$\nu\|D_k w_D\|_a+S\lesssim S_V/a_0$, by \eqref{engax:weak} and
$m(\eta),\rho\gtrsim a_0$. All other terms use the weighted
vorticity and force bounds above. This gives
\begin{align*}
 L|((1-\theta)w_D,g)_a|
 &\lesssim S_V\left(
 \left\|\frac{D_k g}{\rho(d+x)}\right\|_a+
 \left\|\frac{g}{\rho(d+x)^2}\right\|_a+
 \frac{\|g\|_{a,\operatorname{supp}\theta'}}{a_0d^2}\right).
\end{align*}
For the first test, and for the second when $pd\ge1$, wall Hardy
bounds the parentheses by $C[(\beta d)^{-1}+(a_0d)^{-1}]$.
Here $\delta^{3/2}\sqrt p/(a_0d)\lesssim1$ and $\beta\ge a_0$.
For the second test when $pd<1$, the local adjoint equation as in
region IV gives $|g'|+p|g|\lesssim q/\sqrt p$ on $r>1/2$.
Since
\[
 \int_0^{1/2}\frac{dx}{\rho^2(d+x)^2}
 \lesssim \frac1d+\frac1{qd^2}\lesssim\frac1d ,
\]
the parentheses are now bounded by
$C[q/p+q/(a_0\sqrt{pd})]$. Multiplication by
$\delta^{3/2}\sqrt p$ gives a bounded quantity since
$q\asymp d^{-1}$ and $\delta\le d$. This proves the exterior estimate.

On the critical annulus apply \eqref{engvp:primitive} to
$u=\theta w_D/(4r^2)$ with $\tau=\sqrt{\delta/q}\le d$, since
$qd\ge1$ and $\delta\le d$. We take the smoothing kernel supported in
$[-1/8,1/8]$ before dilation. The frozen equation
$\mathcal A u=\partial_y B_1+B_0$ satisfies
$\|MB_1\|_2+\delta\|B_0\|_2\lesssim S_V$ as in Lemma~\ref{rw12:primitive}.
In particular the terms without a multiplier use
$(\delta/d+\delta p)/a_0=t/a_0\lesssim1$ and the bounded derivatives of
$1/(4r^2)$ on the ring.
With $S_\tau$ the compact two-moment smoothing in that estimate, put
\begin{align*}
 \psi_{2,D}&=\partial_y^{-2}(1-S_\tau)u,\qquad
 \psi_{1,D}=\psi_D-\psi_{2,D},\\
 L\delta^{3/2}\|S_\tau u\|_{L^1(dy)}+Lq\delta\|\psi_{2,D}\|_{L^2(dy)}&\lesssim S_V,\\
 B\psi_{1,D}&=(1-\theta)w_D+4r^2S_\tau u
               -4\partial_y\psi_{2,D}+k^2\psi_{2,D}.
\end{align*}
At a point $r_*$ in the critical annulus, $1-r_*\asymp d$, and the values $g(r_*)$ give
\[
\|D_k B_D^{-1}\delta_{r_*}\|_a\lesssim p^{-1/2},\qquad
\|B_D^{-1}\delta_{r_*}\|_a\lesssim p^{-1/2}\min(d,p^{-1}).
\]
Integrating against $S_\tau u$ and using $q\min(d,p^{-1})\le2$,
we obtain the desired estimate for the smoothed source.
For the primitive $\partial_y^{-2}(1-S_\tau)u$, integrating by parts in the first-order term of the elliptic operator,
we bound the remainder in both cases by $Cq$ times the $L^2$ norm of the primitive, where
$\sqrt{\nu Lp}/(L\delta)=\sqrt{p\delta}\lesssim1$.

\emph{Step 3. The vorticity for the source $f$.} By the Dirichlet estimate without the Fourier multiplier, we have
$\nu(\|D_k w_D\|_0+\delta^{-1}\|w_D\|_0)\lesssim R_0$.
For the bound by $R_1$, take a smooth even cutoff $\chi$ which
vanishes on $|z|\le1/8$ and equals one on $|z|\ge1/4$. Let
\[
 X=1-r^2,\qquad \xi=\chi(y/\delta)\chi(X/h),\qquad
 w_0=\xi f/V_s .
\]
Since $y+X=d$ and $h\le\delta\le d$, the two omitted strips are
disjoint even at $d=\delta$, and $|y|\ge3d/4$ on $X\le h/4$.
Using $\|f\|_{\infty,r>1/2}\lesssim N_f/\sqrt q$,
$\|f/r\|_0\le N_f$ and $p\delta\lesssim1$, we get
\begin{align*}
 \nu(\|D_k w_0\|_0+\delta^{-1}\|w_0\|_0)
 &\lesssim\delta^3\left[\delta^{-1}+
 \frac{\delta^{-3/2}+d^{-1}h^{-1/2}}{\sqrt q}\right]N_f,\\
 \delta\|(1-\xi)f\|_0&\lesssim\delta^{3/2}N_f/\sqrt q .
\end{align*}
Here $\int_{|y|>\delta/8}|y|^{-4}\,dy\lesssim\delta^{-3}$ and
$\delta^3/(d\sqrt h)=h^{3/2}$. Both bounds are $O(R_1)$ since
$L\le q$ and $L\delta\lesssim1$. For $e=w_D-w_0$ we have
$P_ze=(1-\xi)f+\nu Bw_0$, $e(1)=0$. The energy estimate of
Lemma~\ref{rw14:dirichlet} with $j=0$ gives
\[
 \nu(\|D_k e\|_0+\delta^{-1}\|e\|_0)
 \lesssim\delta\|(1-\xi)f\|_0+\nu\|D_k w_0\|_0 .
\]

\emph{Step 4. The bound for $\psi_D$ for the source $f$.} We use the same two families of $g$ in the measure $r\,dr$. In the core, $|g|\lesssim p^{-1/2}$, and with $V_s=il(\lambda-r^2)$,
writing $\chi=\chi(y/\delta)$, we have
\[
 |(w_D,(1-\chi)g)_0|\lesssim\sqrt{\delta/p}\,\|w_D\|_0,\qquad
 \|D_k(\chi g/\bar V_s)\|_0\lesssim (L\delta^{3/2}\sqrt p)^{-1}.
\]
After multiplication by $\sqrt\nu L$ the core and diffusion terms
are bounded by $C\sqrt{L/p}\min(R_0,R_1)$. For the second family with $q\gg p$, we use
$|g|\lesssim q(d+|y|)/\sqrt p$ and $qd\lesssim1$. The term with the
source satisfies
\[
 L|(f,\chi g/\bar V_s)_0|
 \lesssim \min\{[(p\delta)^{-1/2}+q/p]\|f\|_s,\ N_f/p\}.
\]
Here, for the bound by $N_f/p$, we subtract $(f\bar g)(0)$ in the variable $y$
on the symmetric interval $|y|<c/q$. Apart from a constant phase, the odd part of $1/\bar V_s$ has zero integral, and its even part has a uniformly bounded $L^1$ norm. The differences of $f$ and of the first family from their values at zero are bounded by $CN_f\sqrt{|y|}$ and $C\sqrt{|y|}$, respectively, and for the second family, the difference is at most
$Cq|y|/\sqrt p$. On $c/q<|y|<d/2$, we use
$\|1/y\|_2\lesssim\sqrt q$, and on $|y|>d/2$, we
use Hardy's inequality at the wall. Since
\[
 \sqrt\nu[(p\delta)^{-1/2}+q/p]\lesssim\delta q/L,\qquad
 \sqrt\nu/p\le\delta^{3/2}/\sqrt L ,
\]
we conclude that $\sqrt\nu L(\|D_k\psi_D\|_0+q\|\psi_D\|_0)
\lesssim\min(R_0,R_1)$.
\end{proof}

\begin{lemma}[Forced wall moment in region V]\label{rw14:Vmoment}
Under the assumptions of Lemma~\ref{rw14:Vbody}, we have
\[
   \Gamma |(w_D,J)_0|\lesssim\min(S_V,R_0,R_1),
   \qquad \Gamma=\nu\beta h^{-3/2}.
\]
\end{lemma}

\begin{proof}
\emph{Step 1. The bound by $S_V$.} In the critical ring, we use the frozen equation as above. By its Fourier transform and the Cauchy--Schwarz inequality in the input
frequency, we have
\[
 |\widehat{\theta w_D}(\eta)|
 \lesssim (1+|\eta|/q)(1+p\delta)\,S_V/(L\delta^{3/2}),
\]
since the integrals in $t<z$ of the squares of the rescaled kernel $e^{-c\int_t^z u^2du}$ and of $t$ times this kernel
are bounded. We take the inner product with the localized function $J$,
for which the $L^1$ norm of the Fourier transform with the weight $1+|\eta|/q$ is
$O((1+pd)^3e^{-cpd})$, integrating by parts three times in $y/d$.
Since $\Gamma/(L\delta^{3/2})\le(qd)^{3/4}$ and $qd=1+pd$,
the ring contributes at most $CS_V/\Gamma$.
On $X=1-r^2\le h/4$, we have $\theta=0$ and $\rho\ge\beta$.
By $w_D(1)=0$, the wall strip removed by $\chi(X/h)$ contributes at most
$Ch^{3/2}\|\rho(1-\theta)w_D'\|_a/\beta\lesssim S_V/\Gamma$.
On the complement, the first-order dual norm of $J$ divided by the potential is at most
\[
 \frac{C}{Ld\beta\sqrt h}
   +\frac{C e^{-cpd}}{Ld^{3/2}\min(1,q\delta)}.
\]
Here the first term includes the derivative of
the wall cutoff of width $h$, and the second is the term with the derivative of the
cutoff of width $d$. Both are $O(1/\Gamma)$, since
$Ldh^2=\nu$ and $\beta\sqrt{h/d}\lesssim\min(1,q\delta)$.
Near the axis, we use
$\|r^a D_k J\|_0\lesssim\sqrt p$, which also holds for $a=-1/2$.
Therefore, $\Gamma|m|\lesssim S_V$.

\emph{Step 2. The bounds by $R_0$ and $R_1$.} For the source $f$, the omitted core and wall collar contribute at most
$C\sqrt\delta e^{-cpd}\|w_D\|_0+Ch^{3/2}\|D_k w_D\|_0$.
For $\xi=\chi(y/\delta)\chi((1-r^2)/h)$ as in Step~3 of the
preceding proof, $L\|D_k(\xi J/\bar V_s)\|_0$ is at most
\[
 C[e^{-cpd}(\delta^{-3/2}+p\delta^{-1/2})
       +\sqrt p/d+1/(d\sqrt h)] .
\]
The term with the source, multiplied
by $L$, is bounded by
$C[e^{-cpd}\delta^{-1/2}+1/(d\sqrt p)]\|f\|_s$ by the Cauchy--Schwarz inequality and by
$C[e^{-c'pd}/\sqrt q+1/(qd\sqrt p)]N_f$ by the same
subtraction for $fJ$ on $|y|<c/q$. The derivative terms use
\[
 \frac{\Gamma}{Ld\sqrt h}=\beta,\qquad
 \frac{\Gamma\sqrt p}{Ld}=\beta\sqrt{ph},\qquad
 \frac{\Gamma(1+p\delta)e^{-cpd}}{L\delta^{3/2}}
 \le(qd)^{3/4}(1+p\delta)e^{-cpd}\lesssim1 .
\]
For the two source terms, $qd=1+pd$ and $L\le p\le q$ give
\begin{align*}
 \frac{\Gamma}{\delta q}
 \left(\frac{e^{-cpd}}{\sqrt\delta}+\frac{1}{d\sqrt p}\right)
 &\lesssim \frac Lq(qd)^{3/4}e^{-cpd}
 +\frac Lp\sqrt{p\delta}\,(qd)^{-1/4}\lesssim1,\\
 \frac{\Gamma\sqrt L}{L\delta^{3/2}}
 \left(\frac{e^{-c'pd}}{\sqrt q}+\frac{1}{qd\sqrt p}\right)
 &\lesssim \sqrt{L/q}\,(qd)^{3/4}e^{-c'pd}
 +\sqrt{L/p}\,(qd)^{-1/4}\lesssim1 .
\end{align*}
Using the last estimate of Lemma~\ref{rw14:Vbody} for the omitted
strips and the diffusion term, we obtain
$\Gamma|m|\lesssim\min(R_0,R_1)$.
\end{proof}

\begin{proposition}[No-slip solution in region V]\label{rw14:Vphysical}
The axisymmetric no-slip meridional solution in region V
can be written as $\Phi=\Phi_1+\Phi_2$, where $\Phi_2$ is supported in
$|y|<(1/3+1/8)d$, such that
\begin{align}
 &\nu\{\mathcal B_s((rw)')+
       \|(k+d^{-1})rw\|_s+\sqrt q|w(1)|\}
 +\sqrt\nu L(\|D_k\Phi_1\|_0+q\|\Phi_1\|_s)
 +Lq\delta\|\Phi_2\|_s\notag\\
 &\hspace{32mm}\lesssim \min(S_V,R_0,R_1).\label{engax:V}
\end{align}
For the estimates by $R_0$ and $R_1$, we can take $\Phi_2=0$. For the swirl the quantity
\[
 \nu\left\{\mathcal B_s(KBv)+q\|K D_kv\|_s+q^2\|Kv\|_s
 +\|K^2(v/r)'\|_s+p\sqrt q\,|v'(1)|\right\}
\]
is bounded by
\[
 C\min\left\{\mathcal B_s(KC),\
 \delta\frac qp N_c,\
 \delta^{3/2}\left(\frac q{\sqrt p}N_c+\frac p{\sqrt q}\|C''\|_0\right)\right\},
 \qquad N_c=\|K D_k C\|_s .
\]
\end{proposition}

\begin{proof}
\emph{Step 1. The meridional part.} Put $v_b=B_D^{-1}b_0$ and take
\[
 \Phi_1=r\psi_{1,D}-(m/M_b)r v_b,\qquad \Phi_2=r\psi_{2,D}.
\]
For the bounds by $R_0,R_1$ we take $\psi_{1,D}=\psi_D$ and
$\psi_{2,D}=0$. Since $a=s-1\le0$,
\[
 \|r g\|_s=\|g\|_a\le\|g\|_0,\qquad
 \|D_k(rg)\|_0\lesssim\|D_k g\|_a,\qquad
 \sqrt\nu L\le\sqrt{\nu Lp}.
\]
Thus Lemma~\ref{rw14:Vbody} gives the Dirichlet terms, using also
$\mathcal B_s((rw_D)')\lesssim\mathcal B_a(w_D')+\|kw_D\|_a$.
Here multiplication by $r$ in the Fourier norm is bounded on the ring.

For the homogeneous solution, $qh\lesssim\beta^2$ gives
$\rho(r)\lesssim\beta(1+(1-r)/h)$. On $\operatorname{supp}\theta$
we have $1-r\gtrsim d$. By \eqref{engax:wallmom},
\begin{align*}
 \|\rho b_0'\|_0 &\lesssim\beta h^{-1/2},\qquad
 \|\theta b_0'\|_0\lesssim h^{1/2}/d\le\beta h^{-1/2},\\
 \|(k+d^{-1})b_0\|_a+\sqrt q
 &\lesssim q\sqrt h+\sqrt q\lesssim\beta h^{-1/2},
\end{align*}
where $h/d=u^{3/2}\le\beta$. As in region IV,
$\|v_b\|_a\le\|v_b\|_0\lesssim h^2/\sqrt p$ and
$\|D_k v_b\|_0\lesssim h^{3/2}$. The corresponding coefficients satisfy
\[
 \frac{\sqrt p\,h^2}{\delta^{3/2}}=\sqrt{p\delta}\,u\lesssim\beta,\qquad
 \frac{qh^{5/2}}{\delta^{3/2}}=t u^{5/4}\lesssim\beta .
\]
Hence the contribution of the correction, including the wall trace, is at most
\[
 C\frac{|m|}{|M_b|}\,\nu\beta h^{-1/2}
 \lesssim \nu\beta h^{-3/2}|m|
 =\Gamma |m|\lesssim\min(S_V,R_0,R_1)
\]
by Lemmas~\ref{rw14:determinant} and~\ref{rw14:Vmoment}.

\emph{Step 2. The swirl.} We detail the modifications to
\eqref{engv:spin-all} at angular order one.
Lemmas~\ref{rw14:dirichlet} and~\ref{rw14:swirlzero} with
$j=s,s-1$ give, for $P_*=\max(p,\delta^{-1})$,
\[
 \nu(\|KBv\|_s+P_*\|K D_kv\|_s+P_*^2\|Kv\|_s)\lesssim\|KC\|_s.
\]
Since $q/P_*\lesssim a_0$ and $m,\rho\gtrsim a_0$, this bounds
$\nu(q\|K D_kv\|_s+q^2\|Kv\|_s)$ by $C\mathcal B_s(KC)$.
For $p\delta\le1$ the comparison in Step~3 of Lemma~\ref{rw14:Vbody},
with $C$ in place of $f$ in the weights $s,s-1$ and coefficients
$1,L$, gives
\[
 \nu(\|K D_kv\|_s+\delta^{-1}\|Kv\|_s)
 \lesssim(\delta^2+\delta^{3/2}/\sqrt p)N_c
 \lesssim\delta^{3/2}N_c/\sqrt p .
\]
Here $\|C\|_{\infty,r>1/2}\lesssim p^{-3/2}N_c$ by the one-dimensional
trace inequality. For $p\delta\ge1$ we use $\|KC\|_s\le N_c/p$.
In either case the lower derivatives are bounded by
$Cq\delta^{3/2}N_c/\sqrt p\lesssim\delta(q/p)N_c$.

On the critical ring and the wall collar $K/p$ and its reciprocal
have uniformly bounded derivatives. Thus the proofs of
Lemmas~\ref{wd:splitspin}, \ref{arch:spincomparison},
\ref{rw13:outerspin} and~\ref{rw13:criticalspin} give the three bounds
for $\nu\mathcal B_s(KBv)$ with the above lower derivatives.
In particular the Neumann smoothing in Lemma~\ref{arch:spincomparison}
uses $C_h=(1-h^2B)_N^{-1}C$. Since $1>|j|$ for $j=s,s-1$,
the two form estimates, with coefficients $1,L^2$ after squaring, give
\[
 \|K(C_h-C)\|_s+h\|K D_kC_h\|_s+h^2\|KBC_h\|_s\lesssim hN_c .
\]
On $I=(1-c/q,1)$ we have $\theta=0$ and
$\int_I\rho^{-2}dr\lesssim q^{-1}$, so
\[
 p\sqrt q\,|v'(1)|
 \lesssim pq\|v'\|_{L^2(I)}+p\|\rho v''\|_{L^2(I)}
 \lesssim q\|K D_kv\|_s+\mathcal B_s(KBv).
\]

Near the axis $v/r^2$ may fail to belong to the weighted space.
Instead we integrate $(r^3(v/r)')'=r^2(Bv+L^2v)$ to obtain
\[
 (v/r)'=\int_0^1 t^2(Bv+L^2v)(tr)\,dt,\qquad
 \|(v/r)'\|_{s,r<1/2}\le\int_0^1t^{1+s}dt\,
 \|Bv+L^2v\|_{s,r<1/2}.
\]
On this disk $\rho=1$ and $\theta=0$. Since
$L^2r^2|(v/r)'|\le L^2r|v'|+L^2|v|$ and
$K^2/r\lesssim qK$ for $r\ge1/2$, it follows that
\[
 \|K^2(v/r)'\|_s\lesssim\mathcal B_s(KBv)+q\|K D_kv\|_s .
\]

\emph{Step 3. The physical force.} Write $\mathcal B_{\ForcingSpace_s}(F)$
for the mixed norm of the physical force in region V. In the axisymmetric mode,
\begin{align*}
 \mathcal B_{\ForcingSpace_s}(F)
 &\asymp \mathcal B_s(KA)+\mathcal B_s(KC)+\mathcal B_s(LrH),\\
 \mathcal B_s(KC)+\mathcal B_s(Lr(A,H))
 &\lesssim\mathcal B_{\ForcingSpace_s}(F).
\end{align*}
Indeed, $Lr/K\le1$ everywhere. On the support of $\theta$, multiplication
by $Lr/K$ is bounded in the Fourier norm by the symbol inequality in
Lemma~\ref{rw14:Vbody}. Near the axis the radial component of the
physical force carries the full weight $K$, whereas the equation for
$w$ uses only $Lr A$.
For differentiable forces, we have
\[
 \|f\|_s\lesssim L\|\nabla_l F\|_s,\qquad
 \|f'\|_0+\|f/r\|_0\lesssim L\|\nabla_l^2F\|_0,\qquad
 N_c\lesssim p\|\nabla_lF\|_s .
\]
Indeed, $H'/r$ is the tangential Hessian of the scalar axial
component, and $L(A/r,C/r)$ is bounded by the tangential Cartesian
derivative of $il F_h$. Therefore, the vector estimate holds with the mixed norm in $\ForcingSpace_s$, with
$\delta q\|\nabla_lF\|_s$, or with
$\delta^{3/2}\sqrt p(\|\nabla_l^2F\|_0+q\|\nabla_lF\|_s)$.
In passing from polar to Cartesian coordinates, the angular order changes by at most three,
and the ratios of $p$, $q$ and their symbols are bounded. The components of the vector Laplacian
are $i w$, $Bv$ and $-(rw)'/(lr)$, respectively.
\end{proof}

\Needspace{8\baselineskip}
\begin{remark}[The gradient of the displacement on the critical ring]\label{axn:V-packet}
The mixed norm of the force in \eqref{engax:V} does not control
$\sqrt\nu L\|\Phi'\|_0$ for the whole function $\Phi$.
Let $l=L>0$ and $0<d<c_0$ be fixed, $\lambda=1-d$ and $\nu=L\delta^3$.
In $y=r^2-\lambda$, let $\chi\in C_c^\infty((-d/4,d/4))$ be equal
to one near zero, and let $0\ne h_0\in\mathcal S(\mathbb R)$ with
$\operatorname{supp}\widehat h_0\subset(1,2)$. Let
\[
 \Phi_\delta=\delta^2\chi(y)h_0(y/\delta),\qquad
 T_0=4r^2\partial_y^2-L^2,\qquad W_\delta=T_0\Phi_\delta.
\]
Then $\Phi_\delta(1)=\Phi_\delta'(1)=0$. We define the two components of the force by
\[
 A_\delta=-i\nu W_\delta/r+Ly\Phi_\delta/r,\qquad
 H_\delta=2\nu\partial_yW_\delta/L+
             2i(y\partial_y\Phi_\delta-\Phi_\delta).
\]
Since $\partial_r=2r\partial_y$, we have
\[
 r(iL^2A_\delta-LH_\delta')=
 -\nu T_0 W_\delta-iLyW_\delta
 =rP_z(W_\delta/r).
\]
On the fixed support, $r\asymp1$, and each term of $Lr(A_\delta,H_\delta)$
is a fixed smooth cutoff times $\delta^j g(y/\delta)$ with
$j\ge2$ and $\operatorname{supp}\widehat g\subset[1,2]$.
Its $L^2$ norm is $O(\delta^{5/2})$. Since the Fourier transform of the cutoff is rapidly decreasing, the norm of the Fourier transform outside
$[1/(2\delta),3/\delta]$ is $O_N(\delta^N)$
for every $N$, while $m\lesssim\delta$ on this interval. Therefore,
\[
 S_V\lesssim\delta^{7/2},\qquad
 \sqrt\nu L\|\Phi_\delta'\|_0\asymp\delta^3,\qquad
 Lq\delta\|\Phi_\delta\|_s\lesssim\delta^{7/2}.
\]
Here the last term is the norm of $\Phi_2$ in
\eqref{engax:V}.
\end{remark}

\subsection{Critical radii separated from the wall}

Proposition~\ref{rw10:leftphys} covers both parts of region I, including the axisymmetric mode. In regions II and III, the weight for rough forces is smaller at the wall. Let
\[
  Q_w=rw,\qquad T_0=\partial_r^2-r^{-1}\partial_r-L^2,\qquad
  T_0\Phi=Q_w,\qquad h=(\nu/L)^{1/2}.
\]

In region II, fix $C_0$ and suppose that
$-L^{-2}\le\sigma\le C_0 e^2$, $\nu L^3\le C_0$ and $|\Im\lambda|\le c e^2$. Let
\begin{align*}
 e&=(\nu/L)^{1/4},& P_*&=e^{-2}=h^{-1},&
 \beta&=\min(1,(L/P_*)^{(1-s)/2}),\\
 a_*&=e+\sqrt{|\lambda|},&
 \xi&=1+(Lr+a_*/r)^{-\eta},&
 \rho&=\min(1,\beta(1+P_*(1-r))),
\end{align*}
where $0<\eta<1/4$. Constants may depend on $C_0,s,\eta,\ell_0$.
Since $Le=(\nu L^3)^{1/4}\le C_0^{1/4}$ and $e\le(\nu_0/\ell_0)^{1/4}$, we can take $\nu_0$ so small that
\[
 \frac L{P_*}=Le^2\le1,\qquad
 \beta=L^{(1-s)/2}e^{1-s},\qquad
 \frac p{\beta^2P_*}\lesssim_{\ell_0}(Le^2)^s\le1 .
\]
In particular $\beta P_*\to\infty$ uniformly as $\nu_0\to0$. Write
$f=il^2 A-lH'$. The identity $T_0(ru)=rBu$ gives
\[
 [-\nu T_0+il(\lambda-r^2)]Q_w=rf,\qquad Q_w=rw .
\]

\begin{lemma}[Axis-core forcing and the wall moment in region II]\label{rw14:IIwall}
Let $w_D$ be the regular solution of $P_z w_D=f$ with $w_D(1)=0$, and let $Q_{w,D}=rw_D$ and $S_{\rm II}=\|\rho Lr(A,H)\|_s$. Then
\begin{align*}
 \nu\big(\|\rho Q_{w,D}'\|_s+L\|Q_{w,D}\|_s+\|Q_{w,D}/r\|_s\big)
   &\lesssim S_{\rm II},\\
  Le\beta\,|m|&\lesssim S_{\rm II}.
\end{align*}
\end{lemma}

\begin{proof}
\emph{Step 1. The weighted energy.} Put $Q=Q_{w,D}$ and, for a fixed $0<\tau<1$, set
\[
 \varpi=\min\{1,\beta[1+\tau P_*(1-r)]\},\quad
 y=\varpi Q,\quad
 X=\sqrt\nu\|(y',Ly,y/r)\|_s,\quad Y=\sqrt L\|ry\|_s .
\]
We have $\tau\rho\le\varpi\le\rho$. Decrease $\nu_0$ after fixing $\tau$ so that $\varpi=1$ on $r\le3/4$. As $|\varpi'|\le\tau P_*\varpi$ and $\nu P_*^2=L$,
\[
 \sqrt\nu\|\varpi'Q\|_s\le2\tau Y,\qquad
 Le^2\|y\|_s^2=\sqrt{\nu L}\|y\|_s^2\le XY .
\]
Since $Q=O(r^2)$ at zero and $Q(1)=0$, integration by parts with $d\mu_s=r^{1-2s}dr$ gives
\begin{align*}
 \Re(-T_0Q,\varpi^2Q)_s
 &=\|(y',Ly)\|_s^2+2s(1-s)\|y/r\|_s^2-\|\varpi'Q\|_s^2\\
 &\quad -2(1-s)\int_0^1\frac{\varpi'}{r\varpi}|y|^2\,d\mu_s,\\
 \nu|\Im(-T_0Q,\varpi^2Q)_s|
 &\le 2\nu\|y'\|_s\big(\|\varpi'Q\|_s+(1-s)\|y/r\|_s\big).
\end{align*}
The last integral in the real part has a nonnegative contribution since $\varpi'\le0$. With $D=|(rf,\varpi^2Q)_s|$, the real and signed imaginary parts yield
\[
 X^2\lesssim_s D+\tau^2Y^2+cXY,\qquad
 Y^2\lesssim_s D+X^2+(C_0+\tau)XY .
\]
Young's inequality in the second estimate gives $Y^2\lesssim_{s,C_0}D+X^2$. Taking $\tau$ and $c$ sufficiently small in the first gives $X^2+Y^2\lesssim D$.
For the term containing $H'$ we have
\[
 -(rH',\varpi^2Q)_s
 =\int_0^1 r\varpi H
 \left(\bar y'+\frac{\varpi'}{\varpi}\bar y+\frac{2-2s}{r}\bar y\right)d\mu_s .
\]
Thus $D\lesssim S_{\rm II}(X+Y)/\sqrt\nu$. On $r>3/4$,
$\sqrt\nu (L+1)|Q|\lesssim \sqrt L\,r|y|$ by $p\lesssim\beta P_*$. On $r\le3/4$ we have $Q=y$. Therefore
\[
 \sqrt\nu\|(\rho Q',LQ,Q/r)\|_s\lesssim X+Y
 \lesssim S_{\rm II}/\sqrt\nu .
\]

\emph{Step 2. A test function for the moment.} For any $Q$ solving the same equation and any scalar $q$ vanishing near zero with $q(1)=0$, integration by parts in $dr$ gives
\begin{align*}
 il\int_0^1(\lambda-r^2)Qq\,dr
 &=\int_0^1\big[il^2rAq+lrH(q'+q/r)\big]\,dr\\
 &\quad-\nu\int_0^1[Q'(q'+q/r)+L^2Qq]\,dr .
\end{align*}
Consequently, with $\mathcal D(q)=\|\rho^{-1}r^{s-1/2}(q',q/r,Lq)\|_{L^2(dr)}$,
\[
 L\left|\int_0^1(\lambda-r^2)Qq\,dr\right|
 \lesssim \big(S_{\rm II}+\nu\|(\rho Q',LQ)\|_s\big)\mathcal D(q).
\]
No boundary value of $H$ or $Q$ is used here.

For $Q=Q_{w,D}$ we have $m=\int_0^1 JQ\,dr$. Take a smooth cutoff $\chi$ which is zero on $[0,1]$ and one on $[2,\infty)$, and put
\[
 \chi_e=\chi(r/(Me)),\qquad \chi_b=\chi(P_*(1-r)),\qquad
 q=\frac{\chi_e\chi_b J}{\lambda-r^2},\qquad M^2>2C_0+2 .
\]
Fix $M$ as above and take $\nu_0$ small enough that $2Me<1/2$. Then $|\lambda-r^2|\ge r^2/2$ on the support. The bounds for $I_1$ and $I_1'$ give, with $c_1>0$ and $C_p=C(1+p)^2\exp(-c_1p)$,
\[
 |J|+r|J'|\le C_p r\quad (r\le1/2),\qquad
 |J|+p^{-1}|J'|\lesssim\exp[-c_1p(1-r)]\quad(r\ge1/2).
\]
In particular,
\begin{align*}
 \mathcal D(q)
 &\lesssim C_p(1+p)\left(\int_{Me}^{1/2}r^{2s-5}dr\right)^{1/2}
       +\beta^{-1}(\sqrt{P_*}+\sqrt p)\\
 &\lesssim C_p(1+p)e^{s-2}+\beta^{-1}e^{-1}
 \lesssim (e\beta)^{-1},
\end{align*}
where $C_p(1+p)\beta e^{s-1}\lesssim1$. The term $\sqrt{P_*}$ comes from $\|\chi_b'\|_{L^2(dr)}$.
Since $Q(1)=0$, Cauchy--Schwarz at zero and integration from the wall yield
\[
 \left|\int_0^1(1-\chi_e\chi_b)JQ\,dr\right|
 \lesssim C_p e^{s+2}\|Q/r\|_s+
 P_*^{-3/2}\beta^{-1}\|\rho Q'\|_s .
\]
By $P_*^{-3/2}=e^3$, $\nu=Le^4$ and Step~1, both contributions are bounded by $C S_{\rm II}/(Le\beta)$. Adding the estimate with $q$ proves the moment bound.
\end{proof}

For the poloidal equation, let
$H_2=\|(r+L^{-1})f/r\|_0$ and $g=-rf$.

\begin{lemma}[Meridional solution at the critical axis]\label{rw14:IImer}
In region II, the no-slip solution satisfies
\begin{align}
 \nu\|(\rho Q_w',LQ_w,Q_w/r)\|_s+
 \nu e^{-s-2}\|\xi(\Phi',L\Phi)\|_0
 \lesssim\min(S_{\rm II},e^{2-s}H_2).
 \label{engax:IIregional}
\end{align}
\end{lemma}

\begin{proof}
\emph{Step 1. The bound for $Q_{w,D}$ by $H_2$.} Use Step~1 of Lemma~\ref{rw14:IIwall} with $\varpi=1$. For $Q=Q_{w,D}$,
\[
 |(g,Q)_s|\le\|f\|_0\|r^{1-s}Q\|_s,\qquad
 r^{1-s}\le
 \begin{cases}
 e^{2-s}/r,& r\le e,\\
 e^{2-s}\sqrt{L/\nu}\,r,&r\ge e.
 \end{cases}
\]
Consequently $\sqrt\nu(X+Y)\lesssim e^{2-s}\|f\|_0\le e^{2-s}H_2$.

\emph{Step 2. The wall moment.} Let $u=Q_{w,D}/r$, so that $P_zu=f$.
Taking real and signed imaginary parts against $u$ in $r\,dr$ gives
\begin{align*}
 \nu\|D_k u\|_0^2 &\le |(f,u)_0|+cLe^2\|u\|_0^2,\\
 L\|ru\|_0^2 &\le |(f,u)_0|+CLe^2\|u\|_0^2 .
\end{align*}
Since $\nu=Le^4$, for every $\alpha>0$,
\[
 Le^2\|u\|_0^2\le Le^2\|ru\|_0\|u/r\|_0
 \le \alpha L\|ru\|_0^2+(4\alpha)^{-1}\nu\|D_k u\|_0^2 .
\]
Taking $\alpha$ small in the second inequality and then $c$ small in the
first, we obtain
\[
 L\|ru\|_0^2+\nu\|D_k u\|_0^2
 \lesssim |(f,u)_0|\le\|f/r\|_0\|ru\|_0 .
\]
To estimate $r^2u$, first use $|(f,u)_0|\le\|f\|_0\|u\|_0$ in the same bound. Then
\begin{align*}
 Le^2\|u\|_0&\lesssim\|f\|_0,\\
 \nu L\|u'\|_0\|ru\|_0
 &\lesssim\sqrt{\nu L}\,|(f,u)_0|\lesssim\|f\|_0^2 .
\end{align*}
Put $d_\sigma=\sigma-r^2$. Taking the imaginary part against $d_\sigma u$ and differentiating $d_\sigma$ once gives
\[
 L^2\|d_\sigma u\|_0^2
 \le L\|f\|_0\|d_\sigma u\|_0+2\nu L\|u'\|_0\|ru\|_0 .
\]
Since $r^2\le|d_\sigma|+C_0e^2$, we get $L\|r^2u\|_0\lesssim\|f\|_0$ for either sign of $\sigma$.
With $C_p$ as in Lemma~\ref{rw14:IIwall}, we have
$\|J/r\|_{0,r<1/2}\lesssim C_p$ and
$\|J/r^2\|_{0,r>1/2}\lesssim p^{-1/2}$. Therefore,
\begin{align*}
 |m|&=\left|\int_0^1 Ju\,r\,dr\right|\\
 &\le \|J/r\|_{0,r<1/2}\|ru\|_0+
       \|J/r^2\|_{0,r>1/2}\|r^2u\|_0\\
 &\lesssim L^{-1}\big[C_p\|f/r\|_0+
                          p^{-1/2}\|f\|_0\big]
 \lesssim_{\ell_0} L^{-3/2}H_2 .
\end{align*}
Here we used $\|f/r\|_0\le L H_2$ and $\|f\|_0\le H_2$. We also have
$\nu\beta P_*^{3/2}L^{-3/2}=e^{2-s}L^{-s/2}\lesssim_{\ell_0} e^{2-s}$.

To pass from $Q_{w,D}$ to $Q_w$, note that $|1-\lambda|\asymp_{\ell_0,C_0}1$. Throughout the strip,
\[
 a_b^{-1}=p+e^{-4/3}+P_*|1-\lambda|^{1/2}\asymp P_*,
 \qquad \Re z=-l\Im\lambda\ge-c\sqrt{\nu L}.
\]
Thus the half-plane bounds of Lemmas~\ref{rw14:layers} and~\ref{rw14:determinant} apply on both sides of the Fourier line. Since $\rho\le\beta(1+P_*(1-r))$ and $p/P_*\lesssim\beta$,
\begin{align*}
 \|\rho r b_0'\|_s
 &\le\beta\big(\|b_0'\|_0+P_*\|(1-r)b_0'\|_0\big)
 \lesssim\beta\sqrt{P_*},\\
 \|(b_0,Lr b_0)\|_s
 &=\|(b_0/r,L b_0)\|_a\lesssim p/\sqrt{P_*}
 \lesssim\beta\sqrt{P_*}.
\end{align*}
Since $Q_w=Q_{w,D}-(m/M_b)rb_0$ and $|M_b|\gtrsim P_*^{-1}$,
the contribution of this correction to the first term of
\eqref{engax:IIregional} is at most
\[
 C\nu\beta P_*^{3/2}|m|=CLe\beta|m|
 \lesssim\min(S_{\rm II},e^{2-s}H_2)
\]
by Lemma~\ref{rw14:IIwall} and the strong moment bound.

\emph{Step 3. The inverse of $T_0$.} We prove that
$L\|\xi(\phi',L\phi)\|_0\lesssim_\eta\|T_0\phi\|_0$ if $\phi(1)=0$. Let $\ScaledRadius=Lr$, $U(\ScaledRadius)=\phi(\ScaledRadius/L)$ and
$J_0=-U''+\ScaledRadius^{-1}U'+U$. For $b=0,\eta$, integrating by parts, where the boundary terms vanish by the regularity at the axis and $U(L)=0$, we have
\begin{align*}
 \Re\int_0^L J_0\bar U \ScaledRadius^{1-2b}\,d\ScaledRadius
 &=\int_0^L (|U'|^2+|U|^2)\ScaledRadius^{1-2b}\,d\ScaledRadius
    +2b(1-b)\int_0^L |U|^2\ScaledRadius^{-1-2b}\,d\ScaledRadius .
\end{align*}
For $b=\eta$, Cauchy--Schwarz pairs $\|J_0\|_{L^2(\ScaledRadius\,d\ScaledRadius)}$ with
$(\int |U|^2\ScaledRadius^{1-4\eta}\,d\ScaledRadius)^{1/2}$. The integrand is at most
$|U|^2\ScaledRadius^{-1-2\eta}$ on $\ScaledRadius<1$ and at most $|U|^2\ScaledRadius^{1-2\eta}$
on $\ScaledRadius\ge1$. By the two identities and
$\xi\le1+\ScaledRadius^{-\eta}$, after scaling back to $r$, we obtain the claim.
Applying it to $T_0\Phi_D=Q_{w,D}$, we get
$\nu e^{-s-2}\|\xi(\Phi_D',L\Phi_D)\|_0\lesssim e^{2-s}H_2$,
since $L\|Q_{w,D}\|_0\lesssim\|f/r\|_0\le LH_2$ and $\nu=Le^4$.

\emph{Step 4. The homogeneous solution.} We have $T_0\Phi_b=rb_0$ and $\Phi_b(1)=0$. By
\eqref{engax:wallmom} with $a_b\asymp P_*^{-1}$,
$\|(1-r)b_0\|_0\lesssim P_*^{-3/2}$.
The part of $rb_0$ in $r<1/2$ has the norm at most
$2\|(1-r)b_0\|_0$, and Step~3 applies to it.
For the remaining part, let $\phi$ be the corresponding solution. The weight $(Lr)^{-2b}$ is bounded on $r>1/2$, and by
Hardy's inequality and $\phi(1)=0$, we have
\[
 \left|\int_{1/2}^1 rb_0\bar\phi\,(Lr)^{-2b}r\,dr\right|
 \lesssim_{\ell_0}\|(1-r)b_0\|_0
   \|\phi/(1-r)\|_{0,r>1/2}
 \lesssim_{\ell_0} P_*^{-3/2}\|\phi'\|_{0,r>1/2}.
\]
Using this in the identities of Step~3 for $b=0$ and $b=\eta$ and adding the two parts of the source,
we get $\|\xi(\Phi_b',L\Phi_b)\|_0\lesssim_{\ell_0,\eta}P_*^{-3/2}$. In the bound by $H_2$, the correction contributes at most $C\nu e^{-s-2}P_*^{-1/2} L^{-3/2}H_2
=C e^{3-s}L^{-1/2}H_2\lesssim_{\ell_0}e^{2-s}H_2$.

\emph{Step 5. The adjoint problem for rough data.} Take $G=(G_1,G_2)\in C_c^\infty(0,1)^2$ with $\|G\|_0=1$. In $r\,dr$ the adjoint of $T_0$ is $T_0^*=\partial_r^2+3r^{-1}\partial_r-L^2$. Let $z_0$ be the regular solution of
\[
 -T_0^*z_0=-(\xi G_1)'-\xi G_1/r+L\xi G_2,\qquad z_0(1)=0 .
\]
Since $\Phi=O(r^2)$ at zero and $\Phi(1)=0$,
\[
 (\xi(\Phi',L\Phi),G)_0=-(Q_w,z_0)_0 .
\]
Write $x=Lr$, $b=Le$, $Z(x)=z_0(x/L)$, $\widetilde G(x)=G(x/L)/L$ and $\Xi(x)=\xi(x/L)$. Then
\[
 \|\widetilde G\|_{L^2(x\,dx)}=1,\qquad
 \Xi(x)\le1+\min\{(x/b)^\eta,x^{-\eta}\}.
\]
For the homogeneous adjoint equation the functions
\[
 u(x)=I_1(x)/x,\qquad v(x)=[K_1(x)-c_LI_1(x)]/x,
 \qquad c_L=K_1(L)/I_1(L)
\]
satisfy $uv'-u'v=-x^{-3}$ and $v(L)=0$. Define
\[
 H_j(t)=\big(t^3j'(t)+2t^2j(t),\ t^3j(t)\big)
 \quad(j=u,v).
\]
Integrating the derivative of $\Xi\widetilde G_1$ by parts in Green's formula gives
\begin{align*}
 I_u(x)&=\int_0^x H_u(t)\cdot\widetilde G(t)\Xi(t)\,dt,\qquad
 I_v(x)=\int_x^L H_v(t)\cdot\widetilde G(t)\Xi(t)\,dt,\\
 Z&=vI_u+uI_v,\qquad Z'=v'I_u+u'I_v+\Xi\widetilde G_1 .
\end{align*}
The last term in $Z'$ follows from $t^3(vu'-uv')=1$.

Put $x_0=\min(1/4,\ell_0/4)$. The cancellation
\[
 t^3v'+2t^2v=-t^2(K_0+c_L I_0)
\]
gives $|H_v|\lesssim t$ for $t\le x_0$, while $|H_u|\lesssim t^2$ there. For $x_0\le t\le L$, the bounds for $K_j$ and $I_j$, $j=0,1$, give
$|H_v(t)|\lesssim_{\ell_0}(1+t)^2\exp(-t)$ since $c_L\lesssim_{\ell_0}\exp(-2L)$. Thus for $x\le x_0$,
\begin{align*}
 |I_u(x)|&\lesssim\left(\int_0^x t^3[1+(t/b)^\eta]^2dt\right)^{1/2}
         \lesssim x^2[1+(x/b)^\eta],\\
 |I_v(x)|&\le\|(1+t^{-\eta})H_v\|_{L^2((0,L),dt/t)}\lesssim1 .
\end{align*}
In particular the second integral stays bounded as $b\downarrow0$. As $|v|+x|v'|\lesssim x^{-2}$ and $|u|+|u'|\lesssim1$ on this interval,
\[
 |Z(x)|\lesssim 1+(x/b)^\eta,\qquad
 |Z'(x)|\lesssim |\Xi\widetilde G_1(x)|+x^{-1}[1+(x/b)^\eta].
\]

We also need an estimate away from zero. Split $\widetilde G$ by a smooth cutoff supported on $t<x_0$ and equal to one for $t<x_0/2$. On $x\ge x_0$ the inner datum contributes a constant times $v(x)$, with coefficient bounded by $\|(1+t^{-\eta})H_u\|_{L^2((0,x_0),dt/t)}$. For the outer datum the weight $\Xi$ is bounded. The corresponding solution $Z_o$ satisfies
\[
 \|(Z_o',Z_o)\|_{L^2(x\,dx)}^2+|Z_o(0)|^2
 \lesssim\|(Z_o',Z_o)\|_{L^2(x\,dx)}
\]
by taking the real part of the rescaled adjoint equation against $Z_o$. The boundary term is $-2\Re\int_0^L Z_o'\bar Z_o\,dx=|Z_o(0)|^2$. Since $Z(L)=0$, it follows that
\[
 \|(Z',Z)\|_{L^2((x_0,L),x\,dx)}+
 \sup_{x_0\le x\le L}|Z(x)|\lesssim1 .
\]

\emph{Step 6. Returning to the physical radius.} With $\chi_e$ as in Lemma~\ref{rw14:IIwall} put
\[
 q=\chi_e r\bar z_0/(\lambda-r^2).
\]
We claim that $\sup_{r\le2Me}|z_0(r)|+e^{2-s}\mathcal D(q)\lesssim1$. The supremum follows from Step~5 since $x/b=r/e$. For $r\ge Me$,
\[
 |q'|+|q|/r+L|q|\lesssim |z_0|/r^2+(|z_0'|+L|z_0|)/r .
\]
On $r<1/2$ we have $\rho=1$. The square of this part of $\mathcal D(q)$ is bounded by
\[
 C L^{4-2s}\int_{Mb}^{L/2}
 \big[x^{2s-5}|Z|^2+x^{2s-3}(|Z'|^2+|Z|^2)\big]dx .
\]
For $Mb<x<x_0$, Step~5 bounds the integral by
\begin{align*}
 C\int_{Mb}^{x_0}x^{2s-5}[1+(x/b)^\eta]^2dx
 +C\sup_{x\ge Mb}\{x^{2s-4}[1+(x/b)^\eta]^2\}
 \lesssim b^{2s-4},
\end{align*}
since $s+\eta<2$. This part is absent if $Mb\ge x_0$. For $x\ge x_0$ the integral is $O(1)$, which is $O_{C_0}(b^{2s-4})$ since $b\le C_0^{1/4}$. Taking square roots gives $L^{2-s}b^{s-2}=e^{s-2}$. On $r>1/2$ the contribution is at most
\[
 C\beta^{-1}\|(Z',Z)\|_{L^2((L/2,L),x\,dx)}
 \lesssim\beta^{-1},\qquad e^{2-s}/\beta=e L^{-(1-s)/2}\lesssim_{\ell_0}1 .
\]
This proves the claim.

Apply the test identity of Lemma~\ref{rw14:IIwall} to $Q_w$ itself. It is applicable because $q(1)=0$, although $Q_w(1)$ need not vanish. By Steps~1--2 and the claim,
\begin{align*}
 |((1-\chi_e)Q_w,z_0)_0|
 &\lesssim e^{s+2}\|Q_w/r\|_s\lesssim e^{s+2}S_{\rm II}/\nu,\\
 |(\chi_e Q_w,z_0)_0|
 &\lesssim L^{-1}\mathcal D(q)S_{\rm II}
 \lesssim e^{s-2}S_{\rm II}/L=e^{s+2}S_{\rm II}/\nu .
\end{align*}
Taking the supremum over $G$ proves \eqref{engax:IIregional}.
\end{proof}

\begin{lemma}[Swirl at the critical axis]\label{rw14:IIswirl}
Let $P_zv=C$ with $v(1)=0$, where $v$ is regular at the axis, and let
\[
 H_c=\|\xi K(\partial_r,L)(C/r)\|_0.
\]
In region II, we have
\[
 \nu\|\rho KBv\|_s+\nu\|K^2(\partial_r,L)(v/r)\|_s
 \lesssim\min(\|\rho KC\|_s,e^{2-s}H_c).
\]
\end{lemma}

\begin{proof}
\emph{Step 1. The rough source.} Write $\mathcal E(v)$ for the left-hand side. The first bound of Lemma~\ref{rw10:axsymswirl} applies with $B=v$, $F_\theta=C$, $d=e$, $P=P_*$ and $A_r=K$. Indeed $p\asymp_{\ell_0}L$, so the wall weights are comparable. This gives
$\mathcal E(v)\lesssim\|\rho KC\|_s$. At the axis the estimate is for the difference $v'-v/r$. In fact
\[
 (r^3(v/r)')'=r^2(Bv+L^2v),\qquad
 (v/r)'(r)=\int_0^1 t^2(Bv+L^2v)(tr)\,dt .
\]
The dilation in $\|\cdot\|_s$ costs at most $t^{s-1}$, and $\int_0^1 t^{s+1}\,dt<\infty$.

\emph{Step 2. The core.} Put $u=C/r$ and $r_0=\min(1,L^{-1})$. Averaging on $[r_0/2,r_0]$ gives $|u(t)|\lesssim H_c/(Lr_0)$ at some $t$ in this interval. If $a_*<r_0$, then
\[
 \int_{a_*}^{r_0}\frac{dr}{r\xi^2}
 \lesssim \int_{a_*}^{r_0}\big[(Lr)^{2\eta}+(a_*/r)^{2\eta}\big]\frac{dr}{r}
 \lesssim_\eta 1 .
\]
Below $a_*$ we use $\xi\ge1$. Integrating $u'$ from $t$ and using Cauchy--Schwarz gives
\[
 |u(r)|\lesssim H_c(1+\log_+(a_*/r))^{1/2},\qquad Lr\lesssim1 .
\]
Take $M_0$ sufficiently large depending on $C_0$. If $a_*>M_0e$, then
$|\lambda|=(a_*-e)^2$, $|\Im\lambda|\le ce^2$ and $\sigma\le C_0e^2$ imply $-\sigma\asymp a_*^2$.
Let $t_*=a_*/e$ and $r_c=M_1 e/t_*$ with $M_1\gg M_0^2$ fixed. Then $Lr_c\lesssim1$. For $\chi_0$ equal to one on $r\le r_c$ and supported in $r<2r_c$, the change of variable $r=r_c t$ gives
\[
 \|\rho K\chi_0 C\|_s
 \lesssim H_c r_c^{2-s}(1+\log_+(a_*/r_c))^{1/2}
 \lesssim H_c e^{2-s}\frac{(1+2\log t_*)^{1/2}}{t_*^{2-s}}
 \lesssim_s e^{2-s}H_c .
\]

\emph{Step 3. The exterior annuli.} Decompose $1-\chi_0=\sum_R\chi_R$ on dyadic annuli $r\asymp R\gtrsim r_c$, with $|\chi_R'|\lesssim R^{-1}$ and bounded overlap. Take the last radius to be $1$. On slightly enlarged annuli $I_R$ set
\[
 d_R=(R^2+a_*^2)^{1/2},\quad h_R=e^2/d_R,\quad K_R=1+LR,\quad
 D_R=\|(u',Lu,u/R)\|_{0,I_R}.
\]
If $a_*\le M_0e$, then $R/a_*\gtrsim M_1/M_0^2$. Otherwise $-\sigma\asymp a_*^2$. Thus, with $V_\lambda=il(\lambda-r^2)$,
\[
 |\partial_r^j V_\lambda^{-1}|\lesssim (Ld_R^2)^{-1}R^{-j}
 \quad(0\le j\le2),\qquad
 h_R/R\lesssim M_1^{-1},\qquad Lh_R\le Le\lesssim1 .
\]
Smooth $\chi_Ru$ with a compactly supported kernel of integral one at scale $h_R$, using reflection at the wall, and denote the result by $u_R$. On $I_R$ the measures $r\,dr$ and $R\,dr$ are comparable. Consequently
\[
 h_R^{-1}\|u_R-\chi_Ru\|_0+
 \|(u_R',Lu_R,u_R/R)\|_0+h_R\|u_R''\|_0\lesssim D_R .
\]
For $v_R=r u_R/V_\lambda$ extended by zero off $I_R$,
\[
 P_zv_R-\chi_RC=r(u_R-\chi_Ru)
 -\nu r(\partial_r^2+3r^{-1}\partial_r-L^2)(u_R/V_\lambda).
\]
Using $\nu/(Ld_R^2)=h_R^2$ and $h_R K_R/R\lesssim1$ gives
\begin{align*}
 \|\rho K(P_zv_R-\chi_RC)\|_s+\mathcal E(v_R)
 &\lesssim (h_R R^{1-s}K_R+h_R^2 R^{-s}K_R^2)D_R\\
 &\lesssim h_R R^{1-s}K_R D_R .
\end{align*}
For $LR\ge1$, $|u|/R\le L|u|$. For $LR<1$ use Step~2. Hence
\[
 K_R D_R\lesssim H_c(1+\log_+(a_*/R))^{1/2},\qquad
 \frac{h_R R^{1-s}}{e^{2-s}}\le
 \left(\frac e{a_*}\right)^s
 \begin{cases}
 (R/a_*)^{1-s},&R\le a_*,\\
 (a_*/R)^s,&R>a_* .
 \end{cases}
\]
Both dyadic series converge including the logarithmic factor, since $0<s<1$. Thus $v_{\rm app}=\sum_Rv_R$ satisfies
\[
 \mathcal E(v_{\rm app})+
 \|\rho K[P_zv_{\rm app}-(1-\chi_0)C]\|_s\lesssim e^{2-s}H_c .
\]

\emph{Step 4. The wall value.} On the outer annulus $K\asymp p$. The one-dimensional trace inequality gives
$\|u\|_{L^\infty(1/2,1)}\lesssim H_c/(p\sqrt L)$. Since $|V_\lambda(1)|\gtrsim L$, reflection and convolution give
$|v_{\rm app}(1)|\lesssim H_c/(Lp\sqrt L)$.
Put $v_b=v_{\rm app}(1)\zeta((1-r)/h_1)$ with $\zeta(0)=1$ and $\zeta$ supported in $[0,1)$. Here
$h_1=e^2/(1+a_*^2)^{1/2}\asymp_{\ell_0} e^2$, $ph_1\lesssim\beta$ and $\rho\lesssim\beta$ on the support. Therefore
\begin{align*}
 \|\rho KP_zv_b\|_s+\mathcal E(v_b)
 &\lesssim (\beta pL\sqrt{h_1}+\nu p^2 h_1^{-1/2})|v_{\rm app}(1)|\\
 &\lesssim \beta e L^{-1/2}H_c=e^{2-s}L^{-s/2}H_c .
\end{align*}
Apply Step~1 to $v-v_{\rm app}+v_b$, which has zero trace. Steps~2--4 bound the norm of its source by $Ce^{2-s}H_c$, proving the second estimate.
\end{proof}

\paragraph{Physical forces and wall traces in region II.}
For the meridional datum and the swirl datum, respectively, we have
\begin{align*}
 (1+(Lr)^{-1})|f|
 &\le L^2|A|+L|H'|+L|A/r|+|H'/r|,\\
 K|(\partial_r,L)(C/r)|
 &\lesssim |(C'-C/r)/r|+L(|C'|+|C/r|)+L^2|C|.
\end{align*}
The term $H'/r$ is the angular entry of the horizontal Hessian of $H$. The mixed radial and angular entry for $Ce_\theta$ is $-(C'-C/r)e_r/r$. Projecting the corresponding entry for $Ae_r+Ce_\theta$ onto $e_r$ isolates this term. Thus $H_2+H_c\lesssim\|\xi\nabla_l^2 F\|_0$.

For the meridional trace, $\psi'(1)=0$, $lZ'(1)=-w(1)$ and $(\Delta_l\Phi)(1)=w(1)=-m/M_b$. Since $\sqrt p\lesssim\beta\sqrt{P_*}$,
\[
 \nu\sqrt p\,|w(1)|\lesssim\nu\beta P_*^{3/2}|m|
 \lesssim\min(S_{\rm II},e^{2-s}H_2).
\]
For the swirl, take $I=[1-1/(4p),1]$. We have
\[
 \int_I\rho^{-2}dr\le |I|+(\beta^2P_*)^{-1}\lesssim p^{-1}.
\]
Integrating $v''$ from $r\in I$ to $1$ and averaging, we obtain
\[
 \nu p^{3/2}|v'(1)|\lesssim
 \nu p^2\|v'\|_{0,I}+\nu p\|\rho v''\|_{0,I}\lesssim \mathcal E(v).
\]
Here $K\asymp p$ on $I$, $v'=v/r+r(v/r)'$ and $v''=Bv-v'/r+k^2v$. This proves the two physical trace estimates.

\subsection{Meridional and swirl estimates at an interior critical circle}

In region III, set $R=\sqrt{\sigma}$, retain $h=(\nu/L)^{1/2}$, and assume that
\[
 R^2\ge h,\qquad \nu L^2\le R\le\sqrt{1-c_0},\qquad
 |l\Im\lambda|\le c\sqrt{\nu L}.
\]
In this case, the critical circle is separated from the wall. Let
\begin{gather*}
 K_R=(1+L^2R^2)^{1/2},\qquad A_*=R^{-s}\sqrt{\nu L K_R},\qquad
 \xi=1+(Lr+R/r)^{-\eta},\\
 \rho(r)=\min\{1,(p/h^2)^{1/4}(1-r+h\sqrt p)\},\\
 \beta=\rho(1)=\min(1,(h^2p^3)^{1/4}),\qquad
 \Gamma_*=\nu\beta h^{-3/2}.
\end{gather*}

We use $0<\eta<1/4$. On a sufficiently small fixed wall collar
$\mathcal C$, the potential $V=il(\lambda-r^2)$ satisfies
$|V|\gtrsim_{c_0}L$. Write $F_1=lrH$, $F_2=lrA$, so that
\[
 g=-rf=(\partial_r-r^{-1})F_1-ilF_2,\qquad
 (-\nu T_0+V)Q_{w,D}=-g,\quad Q_{w,D}(1)=0 .
\]
Since $h^2p^3\lesssim_{\ell_0}\nu L^2\le C_{\ell_0}R$,
\[
 \beta\asymp_{\ell_0} h^{1/2}p^{3/4},\qquad
 ph\lesssim\beta^2,\qquad a_b\asymp h.
\]

Indeed, $z=il(\lambda-1)$, $c_0\le1-R^2\le1$ and
$|\Im\lambda|\le ch$, so
\[
 \sqrt{|z|/\nu}=h^{-1}|\lambda-1|^{1/2}\asymp_{c_0} h^{-1},
 \qquad a_b^{-1}=p+h^{-2/3}+\sqrt{|z|/\nu}\asymp_{c_0,\ell_0} h^{-1}.
\]
We use the half-plane version of Lemma~\ref{rw14:layers} with this
$a_b$. Its hypotheses hold since $\Re z=-l\Im\lambda\ge-c\sqrt{\nu L}$.

\begin{lemma}[Recovery of the no-slip wall in region III]\label{rw14:IIIwall}
Suppose $\Phi_D=\Phi_{1,D}$ on $\mathcal C$ and
\[
 \|\rho(F_1,F_2)\|_{s,\mathcal C}
 +\nu\|\rho Q_{w,D}'\|_{s,\mathcal C}
 +A_*\|(\partial_r,L)\Phi_{1,D}\|_0\le R_* .
\]
Then $\Gamma_*|m|+\nu\sqrt p\,|Q_w(1)|\lesssim R_*$.
Writing $Q_b=rb_0$ and $\Phi_b=r B_D^{-1}b_0$, we also have
\[
 \frac{\nu\|(\rho Q_b',LQ_b,Q_b/r)\|_s+
              A_*\|\xi D_k\Phi_b\|_0+\nu\sqrt p}{|M_b|}
 \lesssim\Gamma_* .
\]
\end{lemma}

\begin{proof}
\emph{Step 1. The wall moment.} In the part of $m=\int_0^1 J Q_{w,D}\,dr$ away from the wall, we integrate by parts
twice in $dr/r$ and use $T_0(rJ)=0$. The terms with derivatives of the cutoff are supported
where $\Phi_D=\Phi_{1,D}$, and they are bounded by
$C(1+p)^C e^{-cp}\|(\partial_r,L)\Phi_{1,D}\|_0$,
since $r^{-1}\lesssim1$ on the support of the cutoff derivatives and
$L\ge\ell_0$. Here $\Gamma_*/A_*\lesssim p^{3/4}R^s/\sqrt{K_R}$.
For the remaining integral, take $\chi_w$ supported in $\mathcal C$
and equal to one near $1$, and let $\zeta_h$ vanish on $1-r<h$
and equal one on $1-r>2h$, with $|\zeta_h'|\lesssim h^{-1}$.
By $Q_{w,D}(1)=0$, the omitted integral is at most
$Ch^{3/2}R_*/(\nu\beta)$. For $v=\chi_w\zeta_h rJ/\bar V$,
integration in $dr/r$ gives
\begin{align*}
 \int\chi_w\zeta_h JQ_{w,D}\,dr
 &=\int\left(F_1\bar v'+ilF_2\bar v
      -\nu Q_{w,D}'\bar v'-\nu L^2Q_{w,D}\bar v\right)\frac{dr}{r},\\
 \|\rho^{-1}D_k v\|_{0}
 &\lesssim\frac{\sqrt p+h^{-1/2}}{L\beta}
 \lesssim \Gamma_*^{-1}.
\end{align*}
Here $(\partial_r-r^{-1})F_1$ pairs with $-v'$ in $dr/r$.
We used $|J(r)|\lesssim e^{-cp(1-r)}$, $\|J\|_{0,\mathcal C}\lesssim p^{-1/2}$,
$\|J'\|_{0,\mathcal C}\lesssim \sqrt p$, $ph\lesssim1$. For the term without a derivative on $Q_{w,D}$,
\[
 \nu L^2\int |Q_{w,D}v|\,\frac{dr}{r}
 \lesssim \frac{L R_*}{\beta}
         \int_0^\infty t^{1/2}e^{-cpt}\,dt
 \lesssim \frac{\sqrt p}{L\beta}\,R_* .
\]

\emph{Step 2. The correction.} By \eqref{engax:wallmom} and
$\rho\le\beta(1+(1-r)/h)$,
\[
 \|\rho r b_0'\|_s\lesssim\beta h^{-1/2},\qquad
 \|(b_0,Lrb_0)\|_s\lesssim p\sqrt h\lesssim\beta h^{-1/2}.
\]
For $\Phi_b$ we use the weighted Dirichlet energy in Steps~3--4 of
Lemma~\ref{rw14:IImer} with $a_b\asymp h$.
That argument only requires $\xi\le1+(Lr)^{-\eta}$ and
$\|(1-r)b_0\|_0\lesssim h^{3/2}$, and gives
$\|\xi(\partial_r,L)\Phi_b\|_0\lesssim h^{3/2}$.
The same bound holds for $\xi\Phi_b/r$: apply the energy with
weight $(Lr)^{-2\eta}$ where $Lr\le1$ and use $1/r\le L$
elsewhere. Finally
\[
 \frac{A_*h^2}{\nu\beta}
 =\frac{R^{-s}h\sqrt{K_R}}{\beta}
 \lesssim R^{1-s}p^{-1/4}\lesssim1 ,
\]
since $\sqrt{K_R}\lesssim\sqrt p$ and $\sqrt h\le R$.
Now $|M_b|\gtrsim h$ by Lemma~\ref{rw14:determinant} and
$\sqrt{ph}\lesssim\beta$. Multiplying the cost of the unit correction
by $|m/M_b|$ proves the assertion.
\end{proof}

We rescale by $r=R\ScaledRadius$ and also write $x=\ScaledRadius$. Let $S_*=R^{-1}$, $J_*=LR$, $K_*=K_R$ and
\begin{gather*}
 \epsilon=(\nu/(LR^4))^{1/3}\le1,\qquad \epsilon J_*\le1,\qquad
 U(\ScaledRadius)=R \ScaledRadius w(R\ScaledRadius),\quad \Phi(R\ScaledRadius)=R^2\phi(\ScaledRadius),\\
 T=\partial_{\ScaledRadius}^2-\ScaledRadius^{-1}\partial_{\ScaledRadius}-J_*^2,\qquad
 H_*(\ScaledRadius)=1+(J_*\ScaledRadius)^{-1},\qquad D_J=(\partial_{\ScaledRadius},J_*).
\end{gather*}
With $g=-rf$, the normalized sources and equations are
\begin{align*}
 (f_1,f_2)(\ScaledRadius)&=\frac{l\ScaledRadius}{LR^2}\,(H(R\ScaledRadius),A(R\ScaledRadius)),\\
 G(\ScaledRadius)&=\frac{g(R\ScaledRadius)}{LR^2}
       =(\partial_{\ScaledRadius}-\ScaledRadius^{-1})f_1-i\operatorname{sgn}(l)J_*f_2,\\
 T\phi&=U,\qquad
 [-\epsilon^3T+i\operatorname{sgn}(l)(\lambda/R^2-\ScaledRadius^2)]U=-G .
\end{align*}
In the remaining part of this section, the norms $\|\cdot\|_0$ and $\|\cdot\|_s$ of rescaled functions are taken with respect to $\ScaledRadius\,d\ScaledRadius$ and $\ScaledRadius^{1-2s}d\ScaledRadius$, respectively. The norms of the sources are
\begin{gather*}
\mathcal R=\|\rho(1-\theta)(f_1,f_2)\|_s+
\|M(\theta(f_1,f_2))\|_2,\qquad N=\|H_*G\|_s,\\
E=\|H_*G/\ScaledRadius\|_0+J_*^{-1}\|G'/\ScaledRadius\|_0 .
\end{gather*}
Here $M$ is the multiplier of region V with $(\delta,q)$ replaced by
$(\epsilon,K_*)$ in the variable $y=\ScaledRadius^2-1$, localized to a fixed small annulus.
In estimates in $x$ we abbreviate the rescaled weights
$\rho(Rx)$ and $\xi(Rx)=1+(J_*x+x^{-1})^{-\eta}$ by $\rho$ and
$\xi(x)$, respectively. In particular,
\[
 \epsilon^{3/2}=h/R^2,\qquad (\epsilon J_*)^3=\nu L^2/R\le1,
 \qquad \epsilon K_*\le\sqrt2 .
\]
Choose $\theta=1$ on $|y|\le c_1$ and $\theta=0$ on
$|y|\ge2c_1$, with $0<4c_1<c_0$. For the two-moment smoothing below
take an even kernel of unit mass supported on $[-c_1,c_1]$
before dilation. Since $\epsilon\le1\le K_*$, the enlarged support
lies in $|y|\le3c_1$, away from both endpoints.

\begin{lemma}[Inverse of the rescaled displacement operator]\label{rw14:greenIII}
Let $T_D^{-1}$ be the regular inverse with zero boundary value at $\ScaledRadius=S_*$. For $t\in(0,S_*)$ and for a source $a'+b$ supported in $\ScaledRadius\asymp R_{\mathrm a}$ in the disk, we have
\[
 \|\xi D_J T_D^{-1}\delta_t\|_0\lesssim \frac{\xi(t)t}{\sqrt{1+J_*t}},
\]
For a divergence source the corresponding bound is
\begin{equation}
 \|\xi D_J T_D^{-1}(a'+b)\|_0
 \lesssim \xi(R_{\mathrm a})\{\|a\|_0+R_{\mathrm a}(1+J_*R_{\mathrm a})^{-1}\|b\|_0\}.
 \label{engax:ring}
\end{equation}
\end{lemma}

\begin{proof}
The absolute value of the Green kernel of $T_D^{-1}$ with respect to
$dt$ is
\[
 \ScaledRadius I_1(J_*\min(\ScaledRadius,t))
    [K_1(J_*\max(\ScaledRadius,t))-c_* I_1(J_*\max(\ScaledRadius,t))],
 \qquad c_*=K_1(J_*S_*)/I_1(J_*S_*).
\]

The factor $\ScaledRadius$ follows from the Wronskian
$W(xI_1(J_*x),xK_1(J_*x))=-x$. Put $X=R_{\mathrm a}$,
$x=Xz$, $t=Xv$, $\mu=J_*X$, $D_\mu=(\partial_z,\mu)$ and
$\mathcal K(z,v)=X^{-1}G_D(Xz,Xv)$ for the displayed positive kernel.
We take $1/2\le v\le2$ and $0<z<S_*/X$. Integrating $a'$ by parts
introduces $-\partial_v\mathcal K$. At the physical wall the kernel
vanishes, so no vanishing trace of $a$ is required. In the distribution
$\partial_z\partial_v\mathcal K$ the jump contributes $\delta_{z=v}$
with coefficient one.

\emph{Local part.} On $1/4\le z\le4$ we have
$\xi(Xz)\asymp\xi(X)$. If $\mu\ge1$, then off the diagonal
\[
 |\partial_z^i\partial_v^j\mathcal K|
 \lesssim\mu^{i+j-1}e^{-c\mu|z-v|},\qquad i,j=0,1.
\]
Indeed $I_1(u),I_1'(u)=O(e^u/\sqrt u)$ and
$K_1(u),K_1'(u)=O(e^{-u}/\sqrt u)$ for $u\ge1/4$.
The reflected exponential is bounded by the same expression since
$\mu(z+v)-2L\le-\mu|z-v|$ and $c_*\lesssim_{\ell_0} e^{-2L}$.
For $\mu\le1$ the local bounds are $O(1)$ by
$I_1(u)=O(u)$, $I_1'(u)=O(1)$, $K_1(u)=O(1/u)$ and
$K_1'(u)=O(u^{-2})$ for $0<u\le4$.
Thus the $L^2(v\,dv)\to L^2(z\,dz)$ norms of
$D_\mu\partial_v^j\mathcal K$ are $O((1+\mu)^{j-1})$ by Schur's
test, including the diagonal term for $j=1$.
For $j=0$ the $L^2(z\,dz)$ norm at fixed $v$ is $O((1+\mu)^{-1/2})$.

\emph{Tails.} For $z<1/4$, $\xi(Xz)\le C z^{-\eta}\xi(X)$.
The small-argument bounds at $\mu z\le1$ give
$|D_\mu\partial_v^j\mathcal K|\lesssim z$ for $\mu\le1$ and
$O(ze^{-c\mu})$ for $\mu>1$, after reducing $c$. For $\mu z>1$
the exponential separation gives the latter bound as well, since
$z^{-1}\le\mu$. For $z>4$ and $\mu\ge1$ both kernels are bounded by
$C e^{-c\mu z}$ and $\xi(Xz)\le2$.
It remains to treat $z>4$, $\mu\le1$. Here
\[
 \mathcal K=\frac{I_1(\mu v)}{\mu}\,F(\mu z),\quad
 F(u)=u(K_1(u)-c_*I_1(u)),\quad
 \left|\partial_v^j\frac{I_1(\mu v)}{\mu}\right|\lesssim1 .
\]
We have $|F|+|F'|\lesssim1$ on $u\le1$, by
$(uK_1)'=-uK_0$ and $(uI_1)'=uI_0$.
For $1\le u\le L$, the bound is $C\sqrt u(e^{-u}+e^{u-2L})$.
The factor $\mu$ in $D_\mu$ cancels the change of measure, giving
\[
 \int_{4}^{S_*/X}\xi(Xz)^2|D_\mu\partial_v^j\mathcal K|^2z\,dz
 \lesssim \int_0^L (1+u^{-\eta})^2(|F|^2+|F'|^2)u\,du\lesssim1
\]
whenever the tail is nonempty. Integrating in $v$ on a bounded interval
gives the two operator bounds on the tails as well.
Since $D_J=X^{-1}D_\mu$ and $x\,dx=X^2z\,dz$, the point source
cost is $X\xi(X)/\sqrt{1+\mu}$ for $X=t$, and the costs for $a'$ and
$b$ are $\xi(X)\|a\|_0$ and $X\xi(X)\|b\|_0/(1+\mu)$,
respectively. This proves \eqref{engax:ring} uniformly across $\mu=1$.
\end{proof}

\begin{proposition}[Meridional estimates in region III]\label{rw14:IIImer}
The physical no-slip meridional solution can be written as $\phi=\phi_1+\phi_2$, where $\phi_2$ is supported in the critical annulus, such that
\begin{align}
 &\epsilon^3\{\|\rho(1-\theta)U'\|_s+\|M(\theta U')\|_2+
              \|(J_*,\ScaledRadius^{-1})U\|_s\}
 +\epsilon^{3/2}\sqrt{K_*}\|\xi D_J\phi_1\|_0
 +\epsilon K_*\|\phi_2\|_0\notag\\
 &\lesssim\min\{\mathcal R,\ \epsilon N,\
                        \epsilon^{3/2}\sqrt{K_*}\,E\}.
 \label{engax:IIIregional}
\end{align}
The decomposition may depend on the source norm. For the estimate by
$\epsilon N$ we can take $\phi_2=0$. In physical coordinates, multiply \eqref{engax:IIIregional} by $LR^{4-s}$. Indeed, if
$\Phi_i(R\ScaledRadius)=R^2\phi_i(\ScaledRadius)$, then
\begin{align*}
 LR^{4-s}\mathcal R
 &=\|\rho(1-\theta)(F_1,F_2)\|_{s,r}
        +R^{1-s}\|M(\theta(F_1,F_2))\|_{L^2(dy)},\\
 LR^{4-s}\epsilon^3\|(J_*,x^{-1})U\|_s
 &=\nu\|(L,r^{-1})Q_w\|_{s,r},\\
 \|\xi(\partial_r,L)\Phi_1\|_{L^2(r\,dr)}
 &=R^2\|\xi D_J\phi_1\|_0,\qquad
 LR^{4-s}\epsilon^{3/2}\sqrt{K_*}=R^2 A_*,\\
 LR^{4-s}\epsilon N
 &=R\epsilon\|(1+(Lr)^{-1})g\|_{L^2(r^{1-2s}dr)},\\
 R^2 E
 &=L^{-1}\|(1+(Lr)^{-1})g/r\|_{L^2(r\,dr)}
   +L^{-2}\|g'/r\|_{L^2(r\,dr)} .
\end{align*}
The subscript $s,r$ denotes the physical measure $r^{1-2s}\,dr$.
In the terms with $M$, physical functions are evaluated at
$r=R\sqrt{1+y}$. There is no change of measure inside $L^2(dy)$.
In fact, $r\,dr=R^2\,dy/2$ and
\begin{align*}
 f_i(x)&=F_i(Rx)/(LR^3),&
 LR^{4-s}/(LR^3)&=R^{1-s},\\
 U'(x)&=R Q_w'(Rx),&
 LR^{4-s}\epsilon^3R&=\nu R^{1-s}.
\end{align*}
Thus the two physical derivative terms are
$\nu\|\rho(1-\theta)Q_w'\|_{s,r}$ and
$\nu R^{1-s}\|M(\theta Q_w')\|_{L^2(dy)}$.
Also $\|\Phi_2\|_{0,r}=R^3\|\phi_2\|_0$.
\end{proposition}

\begin{proof}
\emph{Step 1. The bound by $\epsilon N$.} For $U_D(S_*)=0$, let $u=U_D/\ScaledRadius$. The diffusion operator for $u$ is
$\Delta_{1,J_*}$. By the real and imaginary parts of the equation with the exponents $j=s,s-1$, we have
$\epsilon\|u\|_j+\epsilon^2\|(\partial_{\ScaledRadius},J_*,\ScaledRadius^{-1})u\|_j
\lesssim\|G/\ScaledRadius\|_j$. To see uniformity on the expanding interval, set $F=G/x$ and
$D=(\partial_x,J_*,x^{-1})$. The real part and the signed imaginary
part used in Lemma~\ref{rw14:dirichlet} apply with layer width
$\epsilon$ and the potential $1-x^2$. For the transition band use
$|x-1|<c_1\epsilon$, where $x\asymp1$. The squared mass there is
at most $C\epsilon\|u\|_j\|Du\|_j$ by one-dimensional interpolation.
The spectral shift $c\epsilon^{3/2}$ is absorbed by choosing $c$ small.
To obtain the potential weight, use a fixed cutoff equal to one on
$x<1/3$ and zero on $x>1/2$. On its support the rotated real part gives
$\|u\|_{j,x<1/3}\lesssim\|F\|_j$, since the cutoff errors are at most
$C\epsilon^3\|Du\|_j$. On the complement, testing with
$(1-x^2)u$ times the complementary cutoff gives, with
$Y=\|(1-x^2)u\|_j$,
\[
 Y^2\lesssim \|F\|_j^2+\|F\|_jY+
 \epsilon^3\|Du\|_j(\|xu\|_j+\|u\|_j).
\]
Indeed $|(1-x^2)'|+|1-x^2|/x\lesssim 1+x$ there. Since
$\|xu\|_j\lesssim\|u\|_j+Y$, we obtain $Y\lesssim\|F\|_j$.
Combining $j=s-1$ with $j=s$ multiplied by $J_*^{-1}$, we get
\[
 \|H_*(\epsilon+|1-x^2|)U_D\|_s+
 \epsilon^2\|D U_D\|_s\lesssim N .
\]
Here $U_D'=xu'+u$ and $\|u\|_s=\|u/x\|_{s-1}$.
By the first estimate of Lemma~\ref{rw14:greenIII} and the Cauchy--Schwarz inequality, the bound for $\phi$ follows from
\[
 \int_0^{S_*}\frac{\ScaledRadius^{1+2s}\xi(\ScaledRadius)^2\,d\ScaledRadius}
 {(1+J_*\ScaledRadius)H_*^2(\epsilon+|1-\ScaledRadius^2|)^2}
 \lesssim(\epsilon K_*)^{-1}.
\]
Here, near $\ScaledRadius=1$, we integrate $(\epsilon+|\ScaledRadius-1|)^{-2}$, near zero, we use
$(1+J_*\ScaledRadius)^{-1}\lesssim(K_*\ScaledRadius)^{-1}$, and for large $\ScaledRadius$, we use
$\xi/H_*\lesssim1$, $(1+J_*\ScaledRadius)^{-1}\lesssim K_*^{-1}$ and $s<1$.
In this case, $\phi_2=0$. In physical variables, the part of the wall moment near the wall
is at most $C\|(r+L^{-1})g/r\|_s/(L\sqrt p)$
by the bound with the potential and the norm of $J$. Indeed on the wall collar $|1-x^2|\gtrsim R^{-2}$.
For the part away from the wall use the integration by parts in
Lemma~\ref{rw14:IIIwall} with $\Phi_{1,D}=\Phi_D$.
The near-wall bound is sufficient since
\[
 \frac{\Gamma_*}{L\sqrt p}\lesssim h p^{1/4}
 \lesssim R\epsilon,\qquad
 \left(\frac{hp^{1/4}}{R\epsilon}\right)^3=hRp^{3/4}\lesssim1 .
\]
By the second estimate of Lemma~\ref{rw14:IIIwall} we can therefore
restore the no-slip condition at the cost $C\epsilon N$ in scaled
variables. The multiplier part of the correction is covered since
$\rho\gtrsim1$ on the critical annulus and $\|M\|\le1$.

\emph{Step 2. The bound by $\mathcal R$ for the vorticity.}
We first separate the wall from the critical circle. Take a fixed
cutoff $\chi_w$ supported in the collar $\mathcal C$ and equal to one
near $1$. On $\mathcal C$ solve with zero values at both ends
\[
 (-\nu T_0+V)Y=-(\partial_r-r^{-1})(\chi_w F_1)+il\chi_w F_2 .
\]
Choose $0<\zeta\ll1$ and use the equivalent weight
$\rho_\zeta=\min(1,\beta[1+\zeta(1-r)/(h\sqrt p)])$.
Since $\nu|(\log\rho_\zeta)'|^2\le\zeta^2L$ and
$\operatorname{sgn}(l)\Im V\le-c'L$ there, testing in $dr/r$
with $\rho_\zeta^2Y$ and subtracting a small signed multiple of the
imaginary part from the real part gives
\begin{align*}
 \nu\|\rho_\zeta Y'\|_2^2+L\|\rho_\zeta Y\|_2^2
 &\lesssim \zeta^2 L\|\rho_\zeta Y\|_2^2\\
 &\quad+\|\rho_\zeta(F_1,F_2)\|_{2,\mathcal C}
       (\|\rho_\zeta Y'\|_2+h^{-1}\|\rho_\zeta Y\|_2),\\
 \nu\|\rho Y'\|_2+(\nu/h)\|\rho Y\|_2
 &\lesssim LR^{4-s}\mathcal R .
\end{align*}
Here $Lh\lesssim1$, and we absorb the first term before replacing
$\rho_\zeta$ by $\rho$. This coercive estimate also gives solvability.
Take another cutoff $\widetilde\chi_w=1$ on $\operatorname{supp}\chi_w$,
vanishing near the inner end of the collar. The commutator on $Y$ has
norm at most $C\nu\|(Y',Y)\|_{2,\operatorname{supp}\widetilde\chi_w'}
\lesssim LR^{4-s}\mathcal R$, since $\rho\gtrsim1$ there.
Moreover $ph\lesssim\beta$ controls the unweighted term
$\nu\|(L,r^{-1})\widetilde\chi_wY\|_{s,r}$.

Write $U^o(x)=U_D(x)-(\widetilde\chi_wY)(Rx)$,
$f_i^o=(1-\chi_w(Rx))f_i$ and $\alpha=\min(1,\epsilon K_*)$.
The normalized equation for $U^o$ has the same divergence source with
$f_i^o$, plus a commutator $e$ satisfying $\|e\|_s\lesssim R\mathcal R$.
The lower bound $m\gtrsim\alpha$ for the symbol gives
\[
 \|(1-\theta)f_i^o\|_s+\|M(\theta f_i^o)\|_2+
       \alpha\|f_i^o\|_s\lesssim\mathcal R.
\]
Let $P=-\epsilon^3T+i\operatorname{sgn}(l)(\lambda/R^2-x^2)$.
For $Pv=(\partial_x-x^{-1})a+J_*b+e_0$ with zero wall value,
\[
 \epsilon^3\|Dv\|_s+\epsilon^2\|v\|_s
 \lesssim\|(a,b)\|_s+\epsilon\|e_0\|_s .
\]
Indeed $-\Re(Tv,v)_s=\|D_Jv\|_s^2+2s(1-s)\|v/x\|_s^2$.
The signed test of Step~1 has derivative bounded by $C/\epsilon$,
and the source pairings are bounded by
$C\|(a,b)\|_s(\|Dv\|_s+\epsilon^{-1}\|v\|_s)+\|e_0\|_s\|v\|_s$.
Young's inequality gives the estimate. First apply it to $U^o$ and then to
$(1-\theta)U^o$. The additional sources in the second application
are supported where $x\asymp1$ and satisfy
\[
 \epsilon\big(\|\theta' f_1^o\|_s+
 \epsilon^3\|(U^o,(U^o)')\|_{s,\operatorname{supp}\theta'}\big)
 \lesssim_{c_1}(\epsilon/\alpha)\mathcal R\lesssim_{c_1}\mathcal R .
\]
Consequently
\[
 \epsilon^3\|(1-\theta)DU^o\|_s+
 \epsilon^3 K_*\|\theta U^o\|_s\lesssim\mathcal R ,
 \qquad \epsilon K_*/\alpha\le\sqrt2 .
\]

It remains to control the localized derivative. Put $y=x^2-1$ and
$v=\theta U^o/(4x^2)$. In this coordinate
\[
 x^{-2}T(x^2v)=4(1+y)v_{yy}+8v_y-J_*^2v,\qquad
 x^{-2}(\partial_x-x^{-1})f_1=2\partial_y(f_1/x).
\]
Let $b(y)=y\zeta_0(y/c_1)$ with $\zeta_0=1$ on $[-2,2]$ and
zero off $[-3,3]$. Extending $v$ by zero, we obtain
\[
 (-4\epsilon^3\partial_y^2-i\operatorname{sgn}(l)y
       -\operatorname{sgn}(l)\Im\lambda/R^2)v
  =\partial_y B_1+B_0,\qquad
 B_1=-\theta f_1^o/(2x)+4\epsilon^3 b v_y .
\]
The undifferentiated remainder satisfies
\begin{align*}
 \epsilon\|B_0\|_2
 &\lesssim_{c_1}\epsilon\big(\|f_1^o\|_s+J_*\|f_2^o\|_s+\|e\|_s\big)
       +\epsilon^4\big(\|(U^o)'\|_s+ K_*^2\|U^o\|_s\big)\\
 &\lesssim_{c_1}\mathcal R .
\end{align*}
This uses $\epsilon J_*/\alpha\lesssim1$ for the radial force and
$(\epsilon K_*)^2/\alpha\lesssim1$ for the angular potential.

For the leading coefficient we need a bound uniform when $K_*c_1<1$.
The piecewise differentiable symbol satisfies
\[
 |\eta|\,|m(\xi)-m(\eta)|
 \lesssim |\xi-\eta|(1+|\xi-\eta|/K_*)m(\eta).
\]
For $|\xi-\eta|\le|\eta|/2$ integrate $|m'(t)|\le m(t)/|t|$
and use $m(t)/m(\eta)\le1+|t-\eta|/K_*$.
Otherwise the ratio bound alone suffices. Convolution therefore gives
\[
 \|M(bv_y)\|_2
 \le 3c_1\|Mv_y\|_2+C_{c_1}\|Mv\|_2,\qquad
 C_{c_1}\lesssim\int |t|(1+|t|)|\widehat b(t)|\,dt.
\]
The last term times $\epsilon^3$ is $O_{c_1}(\mathcal R)$ by the ordinary energy estimate.
The frozen estimate in Step~2 of Lemma~\ref{rw12:mixed} gives
\[
 \epsilon^3\|Mv_y\|_2+\epsilon^2\|Mv\|_2
 \lesssim\|MB_1\|_2+\epsilon\|B_0\|_2
 \le C_{c_1}\mathcal R+Cc_1\epsilon^3\|Mv_y\|_2 .
\]
Choose $c_1$ sufficiently small to absorb the last term. Multiplication
by the smooth factors $x^{\pm1}$ localized to the annulus is bounded
in the multiplier norm by the same ratio bound. This controls
$\epsilon^3\|M(\theta U_D')\|_2$ and completes the vorticity estimate.

\emph{Step 3. The bound by $\mathcal R$: the decomposition of $\phi$.}
First suppose $\epsilon K_*\ge c_1/4$. We take $\phi_2=0$.
On the support of $\theta$, $(J_*+\ScaledRadius^{-1})\asymp K_*$.
By \eqref{engax:ring} and Step~2,
\[
 \epsilon^{3/2}\sqrt{K_*}\|\xi D_J T_D^{-1}(\theta U_D)\|_0
 \lesssim\frac{\epsilon^{3/2}}{\sqrt{K_*}}\|\theta U_D\|_s
 \lesssim(\epsilon K_*)^{-3/2}\mathcal R
 \lesssim_{c_1}\mathcal R .
\]
If $\epsilon K_*<c_1/4$, then $\epsilon<c_1/4$ and we use the
localized primitive argument of \eqref{engvp:primitive} with
$(\epsilon,K_*)$ and
$v=\theta U_D/(4\ScaledRadius^2)$. Indeed Step~2 gives
$\|MB_1\|_2+\epsilon\|B_0\|_2\lesssim\mathcal R$ with no multiplier
on $B_0$, as required for the pointwise Fourier bound. The rescaled
frequencies in Lemma~\ref{rw12:primitive} are now
$\epsilon\eta$, the symbol parameter is $\epsilon K_*$ and the
coefficient of $-\epsilon^3\partial_y^2$ is $4$. This gives
\[
\epsilon^{3/2}\|S_\tau v\|_{L^1(dy)}+
 \epsilon K_*\|\partial_y^{-2}(1-S_\tau)v\|_{L^2(dy)}\lesssim\mathcal R,
 \qquad \tau=\sqrt{\epsilon/K_*}.
\]
The primitive is supported strictly inside the annulus, and $T$ applied to it equals
\[
4\ScaledRadius^2(v-S_\tau v)-J_*^2\partial_y^{-2}(1-S_\tau)v .
\]
We put this primitive in $\phi_2$. For the remaining part, by the
two bounds in Lemma~\ref{rw14:greenIII} at $X=1$,
\[
 \epsilon^{3/2}\sqrt{K_*}
  \|\xi D_J(T_D^{-1}(\theta U_D)-\phi_2)\|_0
 \lesssim \epsilon^{3/2}\|S_\tau v\|_1+
 \frac{\epsilon^{3/2}J_*^2}{\sqrt{K_*}}\|\phi_2\|_0
 \lesssim\mathcal R .
\]
Here the ratio of the second coefficient to $\epsilon K_*$ is
$\sqrt{\epsilon K_*}(J_*/K_*)^2\lesssim1$.

For the exterior part let $\chi_X$ be a dyadic partition on $x\asymp X$
with $|\chi_X'|\lesssim X^{-1}$. Put
\[
 q_0=i\operatorname{sgn}(l)(\lambda/R^2-x^2),\qquad
 d_X=\chi_X(1-\theta)/q_0,\qquad a=\epsilon^3 U_D'-f_1 .
\]
The equation gives the exact decomposition
\[
 \chi_X(1-\theta)U_D=(d_X a)'
 -(d_X'+d_X/x)a+
 d_X\big(i\operatorname{sgn}(l)J_* f_2-\epsilon^3J_*^2U_D\big).
\]
We have $|d_X|\lesssim(1+X^2)^{-1}|1-\theta|$ and
\[
 |d_X'|\lesssim\frac{|1-\theta|}{X(1+X^2)}
              +C_{c_1}\mathbf1_{\operatorname{supp}\theta'}.
\]
On this annulus $\|f\|_0\asymp X^s\|f\|_s$. Applying
\eqref{engax:ring} with $J_*X/(1+J_*X)\le1$ and Step~2, we bound
$\|\xi D_J T_D^{-1}(\chi_X(1-\theta)U_D)\|_0$ by
\[
 C\mathcal R\left(
 \frac{\xi(X)X^s}{(1+X^2)\inf_{\operatorname{supp}\chi_X}\rho}
 +\frac{\mathbf1_{\{X\asymp1\}}}{\alpha}\right).
\]
The second term uses the ordinary bounds for $U^o$ and $f_1^o$
on $\operatorname{supp}\theta'$. Its coefficient after multiplication
is $\epsilon^{3/2}\sqrt{K_*}/\alpha\lesssim1$.
Away from the wall we sum $X^s$ for $X\le1$ and
$X^{s+\eta-2}$ for $X\ge1$ since $\xi(X)\le1+X^\eta$.
Only a bounded number of annuli meet the wall collar.
There $X\asymp R^{-1}$, $\xi(X)\lesssim_{\ell_0}1$, and
\[
 \epsilon^{3/2}\sqrt{K_*}\,\beta^{-1}R^{2-s}
 =hR^{-s}\sqrt{K_*}/\beta\lesssim1 .
\]
This proves the displacement bound for the auxiliary solution.
Since $\phi_2$ vanishes on the wall collar, Lemma~\ref{rw14:IIIwall}
applies with $R_*=C LR^{4-s}\mathcal R$. We place the entire no-slip
correction in $\phi_1$.

\emph{Step 4. The bound by $\epsilon^{3/2}\sqrt{K_*}E$.} Let $\chi$ be a smooth even cutoff equal to zero on $|y|\le c_1/4$ and to one on $|y|\ge c_1/2$.
Since $\epsilon\le1$, $1-\chi(y/\epsilon)$ is supported where $\theta=1$. Let
\[
 U_0=-\frac{\chi((\ScaledRadius^2-1)/\epsilon)G}
             {i\operatorname{sgn}(l)(\lambda/R^2-\ScaledRadius^2)}.
\]
In the core,
$\|G'\|_0+K_*\|G\|_0\lesssim J_* E$ and
$\|G\|_\infty\lesssim J_*E/\sqrt{K_*}$. The reciprocal with its
cutoff is $O(\epsilon^{-1})$ and its derivative has $L^2$ norm
$O(\epsilon^{-3/2})$ there. Away from the core let $q$ be the
denominator of $U_0$. Then $|q|\gtrsim1+x^2$ and
$|(q^{-1})'|\lesssim x/(1+x^2)^2$. In particular
\[
 \frac{x^{-s}}{1+x^2}|G'|\lesssim J_*\frac{|G'|}{J_*x},
 \qquad
 \frac{x^{-s}(J_*+x^{-1})}{1+x^2}|G|
 \lesssim J_*\frac{H_*}{x}|G|
\]
because $x^{1-s}/(1+x^2)\le1$. Therefore,
\[
\epsilon^3\|(\partial_{\ScaledRadius},J_*,\ScaledRadius^{-1})U_0\|_s
\lesssim\Big[\epsilon^2J_*+\frac{\epsilon^{3/2}J_*}{\sqrt{K_*}}
+\epsilon^3(1+J_*)\Big]E\lesssim\epsilon^{3/2}\sqrt{K_*}E .
\]
For the reciprocal, put $\tau_0=\operatorname{sgn}(l)\Im\lambda/R^2$
and $q_0(y)=-i\operatorname{sgn}(l)y$. Then
$|\tau_0|\lesssim h/R^2=\epsilon^{3/2}$.
With a fixed even cutoff $\zeta$ on the annulus, equal to one near $y=0$,
\[
 \left\|\zeta\chi(y/\epsilon)
   \left(\frac{1}{q_0(y)-\tau_0}-\frac{1}{q_0(y)}\right)\right\|_{L^1(dy)}
 \lesssim |\tau_0|\int_{|y|\ge c_1\epsilon/4}\frac{dy}{y^2}
 \lesssim\sqrt\epsilon .
\]
The remaining kernel $\zeta\chi(y/\epsilon)/q_0(y)$ is odd. Its Fourier
transform is uniformly bounded by the sine integral estimate
$\sup_{a<b}|\int_a^b (\sin t)/t\,dt|<\infty$ and the uniform bound on
the total variation of $\zeta\chi(y/\epsilon)$.
For a localization $G_c$ equal to $G$ on $\operatorname{supp}\zeta$,
Cauchy--Schwarz and convolution give
\begin{align*}
 \|\widehat G_c\|_1
 &\lesssim K_*^{-1/2}\|(\partial_y,K_*)G_c\|_2
 \lesssim J_* E/\sqrt{K_*},\\
 \|\zeta U_0\|_{H^{-1}_{K_*}}
 &=\|(K_*^2+\eta^2)^{-1/2}\widehat{\zeta U_0}\|_2
 \lesssim K_*^{-1/2}\|\widehat G_c\|_1\lesssim E .
\end{align*}
To use \eqref{engax:ring}, put
$w=(K_*^2-\partial_y^2)^{-1}(\zeta U_0)$ on the line.
Take a fixed cutoff $\zeta_1=1$ on $\operatorname{supp}\zeta$,
supported where $x\asymp1$. Then
\begin{align*}
 \zeta U_0&=\partial_x a+b,\qquad
 a=-\frac{\zeta_1}{2x}\partial_y w,\qquad
 b=\zeta_1 K_*^2w+\left(\frac{\zeta_1}{2x}\right)'\partial_yw,\\
 \|a\|_0+K_*^{-1}\|b\|_0&\lesssim\|(\partial_y,K_*)w\|_2\lesssim E .
\end{align*}
Thus \eqref{engax:ring} controls the core. On each exterior annulus
$x\asymp X$, $\|G\|_{0,x\asymp X}\lesssim J_* X^2 E/(1+J_*X)$.
The coefficient of $E$ from \eqref{engax:ring} is therefore at most
\[
 C\frac{\xi(X)J_* X^3}{(1+J_*X)^2(1+X^2)}
 \lesssim
 \begin{cases}
 X^2,& X\le1,\\
 (J_* X)^{1-\eta},& X\ge1,\ J_*X\le1,\\
 (J_* X)^{-1},& X\ge1,\ J_*X\ge1 .
 \end{cases}
\]
The last two bounds use $\xi(X)\le1+(J_*X)^{-\eta}$.
All three geometric sums are uniform in $J_*$, including $J_*=1$,
so $\|\xi D_J T_D^{-1}U_0\|_0\lesssim E$.

To estimate the physical moment of $U_0$, put
$W_0(r)=U_0(r/R)$ and $\Phi_0(R\ScaledRadius)=R^2 T_D^{-1}U_0(\ScaledRadius)$.
Choose $\chi_w=1$ near $r=1$ with support in $r^2>1-c_0/2$.
There $|\lambda-r^2|\gtrsim1$ and $|W_0|\lesssim |g|/L$.
With $b_l=rJ$ and $T_0 b_l=0$, Green's identity gives
\begin{align*}
 \Phi_0'(1)
 &=\int_0^1 \chi_w JW_0\,dr+
      \int_0^1\Phi_0 T_0[(1-\chi_w)b_l]\,\frac{dr}{r},\\
 |\Phi_0'(1)|
 &\lesssim p^{-1/2}L^{-1}\|g\|_{L^2(r\,dr)}
     +(1+p)^C e^{-cp}\|(\partial_r,L)\Phi_0\|_{L^2(r\,dr)}
 \lesssim R^2 E/\sqrt p .
\end{align*}
Here $L^{-1}\|g\|_{L^2(r\,dr)}\le R^2 E$ and the second integral is
supported where $\chi_w$ varies. Since
$K_*\ge Rp$ and $s\ge1/2$, we have
\[
 \frac{\Gamma_*}{A_*\sqrt p}\lesssim
 \frac{R^s p^{1/4}}{\sqrt{K_*}}\le R^{s-1/2}p^{-1/4}\le1 .
\]
Thus
we can subtract $\Phi_0'(1)\Phi_b/M_b$ at a cost
$C\Gamma_*|\Phi_0'(1)|\lesssim A_*R^2E$ in physical variables.
The corrected approximation has residual force
$-(1-\chi(y/\epsilon))G+\epsilon^3TU_0$ in the equation for the
difference. The support of the first term has length $O(\epsilon)$.
By Step~1 its cost is at most
\[
 C\epsilon\|H_*(1-\chi(y/\epsilon))G\|_s
 \lesssim \epsilon^{3/2}\frac{K_*}{J_*}
               \frac{J_*}{\sqrt{K_*}} E
 =\epsilon^{3/2}\sqrt{K_*}E .
\]
The second term has the required weak form since
\[
 \epsilon^3 T U_0
 =(\partial_{\ScaledRadius}-\ScaledRadius^{-1})(\epsilon^3 U_0')
   -i\operatorname{sgn}(l)J_*
           \big(-i\operatorname{sgn}(l)\epsilon^3 J_*U_0\big) .
\]
Its mixed norm is bounded by
$C\epsilon^3\|(\partial_{\ScaledRadius},J_*)U_0\|_s$, using $\rho,M\le1$.
Applying Steps~2--3 to this term, we obtain the bound by
$\epsilon^{3/2}\sqrt{K_*}E$. For fixed parameters the symbol and wall
weight are bounded below, so the estimates extend by density. In the
$E$ norm a cutoff at $x\asymp t$ produces the error
$O(\|G/(J_*x^2)\|_{0,x\asymp t})=o(1)$ as $t\downarrow0$.
No cutoff at the wall is required for $G$. Taking the decomposition
corresponding to the least of the three bounds gives
\eqref{engax:IIIregional}.

In physical variables $g=-rf$ and $f/l=ilA-H'$. In particular
\begin{align*}
 \|(r+L^{-1})g/r\|_{s,r}
 &\le\|(1+Lr)(ilA-H')\|_{s,r},\\
 LR^2 E&\le\|f\|_{0,r}+L^{-1}\big(\|f'\|_{0,r}+2\|f/r\|_{0,r}\big)
 \lesssim\|\nabla_l^2 F\|_{L^2(D)} .
\end{align*}
Indeed $A/r$ is controlled by the angular derivative of the horizontal
force divided by $r$, and $H'/r$ is the tangential component of the
Cartesian Hessian of the radial scalar $H$. In the rough norm $F_z$
occurs only through $Lr F_z$.
\end{proof}

\begin{lemma}[Swirl at an interior critical circle]\label{rw14:IIIswirl}
In region III, let $P_zv=C$ with zero wall value, and with $b=1+Lr$, let
\[
 N_1=\|bD_k C\|_s,\qquad N_2=\|\xi b(\partial_r,L)(C/r)\|_0+\|C''\|_0.
\]
With the multiplier in the coordinates of region III, we have
\[
 \nu\mathcal B_s(bBv)+\nu\|b^2(\partial_r,L)(v/r)\|_s
 \lesssim\min\big\{\mathcal B_s(bC),\,R\epsilon N_1,\,
             R^{-s}h\sqrt{K_*}\,N_2\big\}.
\]
The same bound holds for the mixed Cartesian Hessian and the $\VelocitySpace_s$
gradient of $ve_\theta$, both multiplied by $\nu$.
\end{lemma}

\begin{proof}
\emph{Step 1. The bound by $\mathcal B_s(bC)$.}
For ordinary data we use \eqref{engax:swirl} at $j=s,s-1$.
At both exponents the real part of $(-Bv,v)_j$ controls
$\|D_kv\|_j^2$, since $1-j^2>0$. Consequently
\[
 L\|D_kv\|_s+L^2\|D_kv\|_{s-1}\lesssim_s\|bBv\|_s .
\]
The integral formula in the proof of Lemma~\ref{rw14:IIswirl} and
$\int_0^1 t^{2+s-1}dt<\infty$ give
$\|(v/r)'\|_s\lesssim_s\|Bv\|_s+L^2\|v\|_s$.
Using $r(v/r)'=v'-v/r$ for the remaining terms yields
\[
 \nu\|b^2(\partial_r,L)(v/r)\|_s+\nu\|bBv\|_s
 \lesssim_s\|bC\|_s .
\]
To pass to mixed data, write
\[
 \mathcal D(v)=\nu\|b^2(\partial_r,L)(v/r)\|_s,\qquad
 \mathcal A(v)=\mathcal D(v)+\nu\|\rho bBv\|_s .
\]
On an annulus away from the axis we can estimate
$b^2|(\partial_r,L)(v/r)|$ by $Cb k|D_k v|$. We use this bound
only for solutions supported in such annuli.

First consider the wall. Let $\eta,\widetilde\eta$ be the inner and
outer collar cutoffs in the proof of Lemma~\ref{rw08:wall}, and let $v_b$
be the extended half-line solution there for the source $\eta C$.
For angular order one, the decaying root has size $A=p+h^{-1}$. Since
$ph/\beta\lesssim1$ and $b\asymp k\asymp p$ on the collar, the two
kernel estimates in that proof give
\begin{align*}
 \mathcal A(\widetilde\eta v_b)
    &\lesssim p\|\rho\eta C\|_2,\\
 \|b[P_z,\widetilde\eta]v_b\|_s
    &\lesssim \nu p\|(v_b',v_b)\|_{2,\operatorname{supp}\widetilde\eta'}
      \lesssim p A^{-1}\|\rho\eta C\|_2 .
\end{align*}
Here $\rho\gtrsim1$ on the support of $\widetilde\eta'$. For the remainder
$w=v-\widetilde\eta v_b$ use the ordinary estimate just proved, with
$P_zw=(1-\eta)C-[P_z,\widetilde\eta]v_b$. This yields
\[
 \mathcal A(v)\lesssim\|\rho bC\|_s .
\]
If $\rho$ is bounded below throughout the disk, the same bound follows
directly from the ordinary estimate.

Next consider the critical annulus. Put $y=r^2/R^2-1$, $t=\epsilon^3$
and let $M$ be the symbol in Section~\ref{engspin:III} with
$K=K_*$ and $d=\epsilon$. For $\epsilon K_*$ bounded below,
$M\gtrsim1$, so the wall estimate suffices. Otherwise, take a smooth
partition $\sum_j\chi_j=1$ on $\operatorname{supp}\theta$ as in
Lemma~\ref{rw08:mixed}. On each extended patch solve for $v_j$ with
source $\chi_j\theta C$, using the original normalization of $v$.
Thus the source after division of the equation by $LR^2$ is
$g_j=\chi_j\theta C/(LR^2)$. For $m=1$ the frozen potential coefficient
is $(1+y_j)^{-1}+J_*^2\asymp K_*^2$. The coefficient estimates of
Lemma~\ref{rw08:mixed} apply without change. In particular,
\[
 K_*\sqrt{K_*^2+\zeta^2}\le(K_*^2+\zeta^2)M(\zeta)
 \quad\Longrightarrow\quad
 t\big(\|M\partial_y^2v_j\|_2+
 K_*\|(\partial_y,K_*)v_j\|_2\big)\lesssim\|Mg_j\|_2 .
\]
Choose $\zeta_j=1$ on $\operatorname{supp}(\chi_j\theta)$, supported
where the extended coefficients agree with the original ones. There
$k\asymp K_*/R$, $b\asymp K_*$, and
$|\partial_r^a\zeta_j|\lesssim R^{-a}$ for $a=1,2$. Thus
\begin{align*}
 [P_z,\zeta_j]v_j
 &=-\nu\big(2\zeta_j'v_j'+(\zeta_j''+r^{-1}\zeta_j')v_j\big),\\
 \mathcal D(\zeta_jv_j)+\|b[P_z,\zeta_j]v_j\|_s
 &\lesssim \nu R^{1-s}R^{-2}K_*^2\|(\partial_y,K_*)v_j\|_2\\
 &\lesssim R^{1-s}K_*\|M(\chi_j\theta C)\|_2 .
\end{align*}
We used $\nu/R^2=tLR^2$. The same right-hand side bounds
$\nu R^{1-s}\|M[\theta b B(\zeta_jv_j)]\|_2$ by the estimate for
$\partial_y^2v_j$ and the smooth multiplier bound. With
$v_e=v-\sum_j\zeta_jv_j$, we have
\[
 P_zv_e=(1-\theta)C-\sum_j[P_z,\zeta_j]v_j .
\]
The wall estimate gives $\mathcal A(v_e)\lesssim\mathcal B_s(bC)$
since $K_*/b$ is a smooth multiplier on the ring. It remains to estimate
the exterior Laplacian of each patch. Put $\psi_j=(1-\theta)\zeta_j$.
By the product rule,
\begin{align*}
 \nu(1-\theta) B(\zeta_jv_j)
 &=\nu B(\psi_jv_j)-[P_z,\theta](\zeta_jv_j),\\
 P_z(\psi_jv_j)
 &=(1-\theta)\chi_j\theta C+[P_z,\psi_j]v_j .
\end{align*}
Both commutators involve only the local solutions, for which we have
already bounded the unweighted first derivatives and the functions
themselves. The first source in the second line is bounded in the
ordinary norm with weight $\rho b$. Applying the wall estimate to
$\psi_jv_j$ and summing the finitely many bounds yields
\[
 \mathcal D(v)+\nu\mathcal B_s(bBv)\lesssim\mathcal B_s(bC).
\]
This localization never requires $v_e/r^2$ to be square integrable
at the axis.

\emph{Step 2. The bound by $N_1$.}
Set $U(\ScaledRadius)=LRv(R\ScaledRadius)$, $G(\ScaledRadius)=C(R\ScaledRadius)/R$,
$k_*^2=\ScaledRadius^{-2}+J_*^2$ and $b_*=1+J_*\ScaledRadius$. Then
\[
 \mathcal P_*U:=
 [-\epsilon^3\Delta_{1,J_*}
   +i\operatorname{sgn}(l)(\lambda/R^2-\ScaledRadius^2)]U=G,\qquad
 \|b_*(\partial_{\ScaledRadius},k_*)G\|_s=R^{s-1}N_1 .
\]
We detail the approximation since the derivative term in the graph
at the axis is different from the one for angular orders $m\ge2$.
Denote $\|b_*(\partial_{\ScaledRadius},k_*)G\|_s$ by $D_1^*$,
and put $t=\epsilon^3$. For $v_{\rm app}=U_{\rm app}(r/R)/(LR)$,
\[
 P_zv_{\rm app}-C=R(\mathcal P_*U_{\rm app}-G),\qquad
 \mathcal D(v_{\rm app})=R^{2-s}t
 \|b_*^2(\partial_{\ScaledRadius},J_*)(U_{\rm app}/\ScaledRadius)\|_s .
\]
We estimate the rescaled residual and the graph of the approximation
by $C\epsilon D_1^*$ before multiplying by $R^{2-s}$.

On the critical annulus let $g$ be one piece of the source, localized
strictly inside $\{\theta=1\}$. If $\epsilon K_*$ is bounded below,
use zero as the approximation, since
$K_*\|g\|_2\lesssim\epsilon K_*\|g\|_{H^1_{K_*}}$.
Otherwise take a cutoff of the frozen inverse $U_j=P_{0,j}^{-1}g$.
By \eqref{engspin:IIIthird} and \eqref{detail:helical-column-gradient},
\begin{align*}
 tK_*\|M(U_j'',K_*^2U_j)\|_2
 &\lesssim\epsilon K_*\|g\|_{H^1_{K_*}},\\
 tK_*^2\|(\partial_y,K_*)U_j\|_2
 &\lesssim \epsilon K_*\sqrt{\epsilon K_*}\|g\|_{H^1_{K_*}} .
\end{align*}
The sum of the two left-hand sides controls the mixed residual by the
commutator estimate of Lemma~\ref{rw08:smoothcore}. It also controls
the derivative of $U_j/\ScaledRadius$ with the indicated weight, since
$\ScaledRadius\asymp1$. The sum of $K_*\|g\|_{H^1_{K_*}}$ over the fixed
number of patches is at most $C D_1^*$.

On a noncritical annulus $\ScaledRadius\asymp X$ let
$k_X=(X^{-2}+J_*^2)^{1/2}$, $B_X=1+X^2$ and denote the local norm by
$D_{1,X}^*$. If $k_X^{-1}\le\epsilon$, the source itself has weighted
norm at most $C\epsilon D_{1,X}^*$. Otherwise take
$\ell=c\sqrt{t/B_X}$, so that $\ell k_X\le c\sqrt\epsilon$.
Mollify the local source $G_X$ at scale $\ell$ as in
Lemma~\ref{rw08:annuli}, using even reflection at the wall, and set
\[
 U_X=\frac{G_{X,\ell}}{i\operatorname{sgn}(l)(\lambda/R^2-\ScaledRadius^2)}.
\]
The derivatives of order $j\le2$ of the reciprocal are bounded by
$C B_X^{-1} X^{-j}$. The errors from smoothing and from differentiating
the quotient are therefore bounded in sum by
\[
 \|b_*(\mathcal P_* U_X-G_X)\|_s+
 t\|b_*(\Delta_{1,J_*}U_X,k_*D_{k_*}U_X)\|_s
 \lesssim\left(\ell+\frac{tk_X}{B_X}+\frac{t}{B_X\ell}\right)D_{1,X}^*
 \lesssim\epsilon D_{1,X}^* .
\]
Here $D_{k_*}=(\partial_{\ScaledRadius},k_*)$ and
$b_*/\ScaledRadius\asymp k_*$. These estimates are summed in squares
by finite overlap. No nonzero approximation reaches the axis.

At the wall let $S_*=R^{-1}$ and $k_S=k_*(S_*)$.
Only a nonzero approximation needs a lift, in which case
$k_S\lesssim\epsilon^{-1}$. For the two terms of the lift in
Lemma~\ref{rw08:lift}, the coefficients of $D_1^*$ satisfy
\begin{align*}
 t^{3/4}S_*^{-3/2}k_S^{1/2}
 &\lesssim \epsilon^{7/4},\\
 t^{1/4}S_*^{-1/2}k_S^{-1/2}\beta
 &\le t^{1/2}S_*^{-3/4}k_S^{1/4}
 \lesssim\epsilon^{5/4},
\end{align*}
where $\beta\le(tk_S^3/S_*)^{1/4}$. Both powers are at most
$\epsilon$ for $0<\epsilon\le1$. Applying Step~1 once to the residual
of the corrected sum yields $R^{2-s}\epsilon D_1^*=R\epsilon N_1$.

\emph{Step 3. The bound by $N_2$: the source.} Let $f=C/r$ and $G(\ScaledRadius)=C(R\ScaledRadius)/R=\ScaledRadius f(R\ScaledRadius)$.
If $LR\le1$, let $0<c\le1/2$ be fixed, let $d_0=\min(1,L^{-1})$, and
split $I=[cR,d_0]$ at $r_*=\sqrt{R/L}$. Since $R\le d_0$, we have
$[d_0/2,d_0]\subset I$. By
$\xi^{-2}\le(Lr+R/r)^{2\eta}$, we get
\[
 \int_I\frac{dr}{r\xi^2}
 \le 2^{2\eta}\left[
   \int_{I\cap(0,r_*)}(R/r)^{2\eta}\frac{dr}{r}
  +\int_{I\cap[r_*,\infty)}(Lr)^{2\eta}\frac{dr}{r}\right]
 \le \frac{2^{2\eta}}{2\eta}(c^{-2\eta}+1).
\]
Therefore, $|f(r)-f(t)|\lesssim_\eta\|\xi f'\|_0$ for $r,t\in I$.
By averaging, we choose $t\in[d_0/2,d_0]$ with
$|f(t)|\le C(Ld_0)^{-1}\|Lbf\|_0$, where $Ld_0\ge\min(1,\ell_0)$. When $LR\le1$ and the annulus extends beyond $d_0$, its
part above $d_0$ has $Lr\ge1$. For $LR\ge1$ the entire annulus
has $Lr\gtrsim1$. On either such part $\mathcal I$ we have
\[
 K_*^2R^{-1}\|f\|_{0,\mathcal I}
 \lesssim \|Lbf\|_{0,\mathcal I},\qquad
 K_*\|f'\|_{0,\mathcal I}\lesssim\|bf'\|_{0,\mathcal I}.
\]
On the part below $d_0$ for $LR\le1$, use the pointwise estimate
just proved and $K_*\le\sqrt2$. Differentiating in $\ScaledRadius$, we have
\begin{align*}
 G'(\ScaledRadius)&=f(R\ScaledRadius)+R\ScaledRadius f'(R\ScaledRadius), & G''(\ScaledRadius)&=R C''(R\ScaledRadius),\\
 \|G''\|_2+K_*\|G'\|_2+K_*^2\|G\|_2&\lesssim N_2
 \qquad(\ScaledRadius\asymp1).
\end{align*}

\emph{Step 4. The bound by $N_2$: the solution.}
First localize $G$ by a smooth cutoff equal to one near the critical
circle and supported strictly inside $\{\theta=1\}$. Call this part $G_c$.
The preceding bound gives $\|G_c\|_{H^2_{K_*}}\lesssim N_2$.
For $\epsilon K_*\gtrsim1$, Step~1 suffices since
$K_*\|G_c\|_2\lesssim K_*^{-1}N_2\lesssim\epsilon^{3/2}\sqrt{K_*}N_2$.
Otherwise let $U_c$ be the sum of the cutoff frozen solutions for $G_c$
in the proof of Lemma~\ref{rw08:smoothcore}. By
\eqref{detail:helical-column-gradient} and \eqref{engspin:IIIsecond},
\begin{align*}
 \|(\partial_{\ScaledRadius},K_*)U_c\|_2
 &\lesssim\epsilon^{-3/2}K_*^{-3/2}N_2,\\
 \epsilon^3\|M\partial_y^2 U_c\|_2
 +\|M(\mathcal P_*U_c-G_c)\|_2
 &\lesssim\epsilon^{3/2}K_*^{-1/2}N_2 .
\end{align*}
The residual estimate follows by commuting the smooth coefficients
through $M$ as in that lemma. Its support lies in $\{\theta=1\}$,
so Step~1 bounds the correction with the factor $K_*$ on this annulus.

For the approximation write $v_c(r)=U_c(r/R)/(LR)$ and abbreviate $U_c$ by $U$. Let $y=\ScaledRadius^2-1$, $\ScaledRadius=r/R$ and $J_*=LR$. The chain rule gives
\begin{align*}
 LR^3 Bv_c(R\ScaledRadius)
  &=4\ScaledRadius^2 U_{yy}+4U_y-(\ScaledRadius^{-2}+J_*^2)U,\\
 r^{1-2s}\,dr&=\tfrac12 R^{2-2s}\ScaledRadius^{-2s}\,dy,\qquad
 \nu=LR^4\epsilon^3,\qquad h=R^2\epsilon^{3/2}.
\end{align*}
On the support of $\theta$, the coefficients $\ScaledRadius^{\pm 2}$ and $b(R\ScaledRadius)/K_*$ are uniformly smooth. For a smooth cutoff coefficient $a$ on this annulus, the symbol inequality for $M$ gives
\[
 \|M(au)\|_2\le C\|(1+|\eta|/K_*)\widehat a(\eta)\|_1\|Mu\|_2 .
\]
Using a slightly larger annulus for the two estimates on $U$, we obtain
\begin{align*}
 &\nu R^{1-s}\|M[\theta b(R\ScaledRadius) Bv_c(R\ScaledRadius)]\|_2\\
 &\quad\lesssim R^{2-s}\epsilon^3 K_*
  \big(\|MU_{yy}\|_2+K_*\|(\partial_{\ScaledRadius},K_*)U\|_2\big)\\
 &\quad\lesssim R^{2-s}\epsilon^{3/2}\sqrt{K_*}\,N_2
 = R^{-s}h\sqrt{K_*}\,N_2 .
\end{align*}

\emph{The complement of the critical annulus.}
For the remaining source, multiply each cutoff below by the complement
of the cutoff defining $G_c$. Its derivatives of order $j$ on $r\asymp R$
are $O(R^{-j})$. Put $t_*=h/R\le R$. Use a dyadic partition in $r\ge t_*$ away from the critical circle. On a shell $r\asymp X$ let
\[
 a_X=\max(R,X),\quad b_X=1+LX,\quad
 H_X=(1+\log_+(R/X))^{1/2},\qquad
 \|u\|_{0,X}^2=\int_{r\asymp X}|u|^2r\,dr .
\]
Here $\log_+ z=\max(0,\log z)$. We claim that
\[
 \|f\|_{0,X}\lesssim X b_X^{-2}H_X N_2,\qquad
 \|f'\|_{0,X}\lesssim b_X^{-1}N_2 .
\]
The derivative bound follows from $\xi\ge1$. For $LX\ge1$ use $Lb_X\|f\|_{0,X}\lesssim N_2$.
For $LX\le1$ use the bound on $f$ at $\min(R,d_0)$ from the preceding argument, with $d_0=\min(1,L^{-1})$. If $d_0<R$, averaging on $[d_0/2,d_0]$ and integrating $f'$ up to $d_0$ gives the same bound. Below $\min(R,d_0)$ use
\[
 |f(r)-f(\min(R,d_0))|
 \le\|f'\|_0\,\big(\log(\min(R,d_0)/r)\big)^{1/2}.
\]
Above $R$ and below $d_0$, the weighted integral of $1/(r\xi^2)$ is uniformly bounded as shown above.

Let $\chi_X$ be a cutoff for such a shell, with $|\chi_X^{(j)}|\lesssim X^{-j}$ for $0\le j\le2$. Away from the wall set
\[
 v_X=\frac{\chi_X C}{il(\lambda-r^2)},\qquad
 P_z v_X-\chi_X C=-\nu Bv_X .
\]
Since $|\lambda-r^2|\gtrsim a_X^2$ on the support, for $0\le j\le2$,
\[
 |\partial_r^j(\chi_X/(\lambda-r^2))|\lesssim X^{-j}a_X^{-2}.
\]
Using $C=rf$, $C'=f+rf'$ and $\|C''\|_0\le N_2$ gives
\begin{align*}
 \nu\|b Bv_X\|_s
 &\lesssim \frac{h^2 b_X X^{-s}}{a_X^2}
 \big(\|C''\|_{0,X}+X^{-1}\|C'\|_{0,X}
               +(X^{-2}+L^2)\|C\|_{0,X}\big)\\
 &\lesssim h^2 a_X^{-2} b_X X^{-s}H_X N_2 .
\end{align*}
The same bound holds for $\mathcal D(v_X)$, since
$b_X/X\asymp k$ there and the estimate above was obtained separately
for each differentiated term. For the summation, put $x_*=h/R^2\le1$
and $J_*=LR$. From $h^2=\nu/L$ and $\nu L^2\le R$ we obtain
\[
 \frac{hL}{R}=x_*J_*\le
 \begin{cases}
 J_*,&J_*\le1,\\
 J_*^{-1/2},&J_*\ge1 ,
 \end{cases}
 \qquad x_*^2J_*^3=\nu L^2/R\le1.
\]
In particular $h b_X\le 2X^2$ for $X\ge R$. Taking $X=2^jR$
or $X=2^{-j}R$ and using $t_*=x_*R$, we have
\begin{align*}
 \sum_{X\ge R}h^2X^{-2-s}b_X
 &\lesssim hR^{-s}\sum_{j\ge0}2^{-js},\\
 \frac{h^2}{R^2}\sum_{t_*\le X<R}X^{-s}b_X H_X
 &\lesssim hR^{-s}
 \left(x_*^{1-s}\sqrt{1+\log(1/x_*)}
       +x_*J_*\sum_{j\ge0}2^{-j(1-s)}\sqrt{1+j}\right)\\
 &\lesssim_s hR^{-s}.
\end{align*}
For the first term in parentheses we summed the geometric progression
starting at the innermost annulus. For fixed $s<1$ its bound is
uniform as $x_*\downarrow0$.
In $r\le t_*$, apply the rough forcing estimate directly, since $b\le 2$ and
\[
 \|bC\|_{s,r\le t_*}\lesssim t_*^{2-s}H_{t_*}N_2
 \lesssim_s hR^{-s}N_2 .
\]

On the wall shell, multiply the algebraic inverse by a cutoff that vanishes at $r=1$ and equals one for $1-r\ge h$. If $h$ is comparable to the width of the shell, take a fixed small multiple of $h$ instead. On this collar $\rho\lesssim\beta$. The one-dimensional trace inequality and the definition of $N_2$ give, on a fixed annulus next to the wall,
\[
 p^2\|C\|_2+p\|C'\|_2+p^{3/2}\|C\|_\infty\lesssim N_2 .
\]
The omitted source and the two derivatives of the cutoff therefore cost at most
\[
 C\beta p\big(\sqrt h\|C\|_\infty+h\|C'\|_2\big)
 \lesssim h p^{1/4} N_2
 \lesssim hR^{-s}\sqrt{K_*}\,N_2 .
\]
Indeed $\beta\le h^{1/2}p^{3/4}$,
$p^{1/4}\le R^{-1/4}K_*^{1/2}$ and $s\ge1/2$.
The unweighted first derivative of the wall cutoff contributes at most
$C h^{3/2}p^2\|C\|_\infty$, which is bounded by the first term
above since $hp/\beta\lesssim1$.

\emph{Step 5. The physical norms.} In Cartesian components, we have
\[
 N_1\lesssim\|b\nabla_lF\|_s,\qquad
 N_2\lesssim\|\xi\nabla_l^2 F\|_0+\|\nabla_l^2F\|_0 .
\]
Indeed, the mixed radial and tangential component of the Cartesian
Hessian of $Ce_\theta$ is $-(C/r)'e_r$. The component with
two radial derivatives is $C''e_\theta$, and the axial derivatives
give $LC'$, $L C/r$ and $L^2 C$. In particular,
\[
 b |(C/r)'|\le |(C/r)'|+L|C'|+L|C/r|,\qquad
 Lb|C/r|=L|C/r|+L^2|C|.
\] The radial and swirl contributions are
orthogonal for each of these differentiations in the polar frame.

Write $J\PlanePoint=\PlanePoint^\perp$ and $u=v/r$. The identities
\begin{align*}
 ve_\theta&=u J\PlanePoint,\qquad
 D_{\PlanePoint}(ve_\theta)=uJ+ru'e_\theta\otimes e_r,\\
 v''&=Bv-u'+L^2v,\qquad
 Lb|v'|+L^2b|v|\lesssim b^2(|u'|+L|u|)
\end{align*}
show why no $v/r^2$ is required. The angular derivative of $uJ$
vanishes, and $r^{-1}\partial_\theta^2D_{\PlanePoint}(ve_\theta)$ is
bounded by $4|u'|$. The other transverse Hessian components, in the
$(e_r,e_\theta)$ frame, are $v''e_\theta$, $-u'e_r$ and $u'e_\theta$.
Thus the only term requiring a multiplier is $Bv$. The shifts of the
angular order are bounded and the corresponding symbols are comparable.
\end{proof}

\paragraph{Assembly of the regional estimates.}
The meridional and azimuthal equations separate by Lemma~\ref{rw14:reduction}. In region II, Lemmas~\ref{rw14:IIwall}--\ref{rw14:IIswirl} bound both components, including the physical wall traces. In region III, the estimates in Lemmas~\ref{rw14:greenIII} and~\ref{rw14:IIIwall} give the bound for $\Phi$ and the no-slip condition in Proposition~\ref{rw14:IIImer}, and Lemma~\ref{rw14:IIIswirl} gives the azimuthal velocity. Finally, Lemma~\ref{rw14:IVwall} and Proposition~\ref{rw14:Vphysical} give the estimates in regions IV and V, respectively. In each region, the Cartesian components of $\Delta_l V$ are obtained by rotating the cylindrical vector
\[
    \left(iw,\ Bv,\ -\frac{(rw)'}{lr}\right).
\]
In this reconstruction, the factor $Lr$ for the axial force and the cancellation $(v'-v/r)/r=(v/r)'$ at the axis are preserved.

\section{Stationary scalar graph estimates}\label{engb:stationary}

We first estimate the wall slope and the scalar problem on the
Fourier line, and then use these estimates for the coupled system.

We take $N=|n|\ge1$, $L=|l|\ge\ell_0$ and $1/2\le s<1$. Throughout this section,
\[
 0<\nu\le\nu_0(\ell_0,s),\qquad \nu L^2\le2,\qquad
 0\le\gamma\le c_s\sqrt{\nu L}.
\]
Let
\begin{gather*}
 \kappa=(N^2+L^2r^2)^{1/2},\qquad k=\kappa/r,\qquad p=\kappa(1),\\
 a=p^2r/\kappa^2,\qquad T=a^{-1}(a\partial_r)'-k^2,\qquad D_k=(\partial_r,k).
\end{gather*}
We denote $\|u\|_s^2=\int_0^1|u|^2r^{1-2s}dr$ and
$\WeightedGradient(v)=\|\sqrt\kappa D_k v\|_s$. In all elliptic problems, we take the solution which is regular at the axis, and $T_D^{-1}$ denotes the inverse with zero wall value. We define
\[
 M(w,v)=(\nu L)^{1/4}\|w\|_s+\sqrt\nu\|kw\|_s
       +\nu^{5/6}L^{2/3}\|w'\|_s+\sqrt L \WeightedGradient(v).
\]

\subsection{Dirichlet comparison and wall slope}

By complex conjugation, we may assume $l=L$. On the Fourier line, let
\begin{gather*}
 Q=-\gamma+i[\omega+l(1-r^2)],\qquad \delta=(\nu/L)^{1/3},\qquad d=|\omega|/L,\\
 A=p+\delta^{-1}+\sqrt{Ld/\nu},\qquad
 B=\sqrt L+[(\nu L)^{1/4}+\sqrt\nu p]A^{1/2}
                      +\nu^{5/6}L^{2/3}A^{3/2}.
\end{gather*}

Let $R^2=\min(1,\max(0,1+\omega/l))$, and let $\eta>0$ be the solution of
$L\eta^3(R+\eta)=\nu$. For $u$ with $u(1)=0$, let
\[
 (-\nu T+Q)u=g_1'+g_2,\qquad G=\|(g_1,g_2/k)\|_s,\qquad
 E=\|D_k u\|_s,\quad U=\|u\|_s .
\]

\begin{lemma}[Dirichlet critical-layer energy]\label{rw17:dirichlet}
The regular Dirichlet solution satisfies
\begin{equation}\label{engt:weak}
                 \nu E+(\nu/\eta) U\le C_s G .
\end{equation}

\end{lemma}
\begin{proof}
\emph{Step 1. The real part.} Let $c=r^{-s}\kappa/p$, so that $c^2a=r^{1-2s}$ and $|c'/c|\le sk$.
Taking the inner product with $c^2u$ in $a\,dr$, we have
\[
 \Re(-Tu,c^2u)_a
 =\int_0^1\bigl(|(cu)'|^2+(k^2-|c'/c|^2)|cu|^2\bigr)a\,dr
 \gtrsim_s E^2,\qquad c_s\nu E^2\le\gamma U^2+C_sGE .
\]

\emph{Step 2. The imaginary part.} We multiply $c^2u$ by a smooth approximation of the sign of
$1+\omega/l-r^2$, which equals this sign for $|r-R|>2\eta$ and has the derivative
$O(\eta^{-1})$, and take the imaginary part. Outside this band, the absolute value of the potential is at least
$c\nu/\eta^2$, and if $1+\omega/l\notin[0,1]$, we use the constant sign.
The terms with the source and with the derivative of this function are bounded by $C_s(\nu E+G)(E+U/\eta)$.

\emph{Step 3. The mass in the band.} Let $I=\{|r-R|\le2\eta\}\cap(0,1)$ and
$d\sigma_s=r^{1-2s}dr$. If $R\le8\eta$, then
\[
 \int_I|u|^2d\sigma_s\le 100\eta^2\int_I k^2|u|^2d\sigma_s .
\]
If $R>8\eta$, let $J=(R-4\eta,R-2\eta)$. For $r\in I$ and $y\in J$, we have
\[
 |u(r)|^2\le 2|u(y)|^2+12\eta\int_{I\cup J}|u'(v)|^2dv .
\]
Averaging in $y$, integrating in $r$ and using
$r^{1-2s}\asymp R^{1-2s}$ on $I\cup J$, we get
\[
 U^2\lesssim_s\eta^2 E^2+\int_{(0,1)\setminus I}|u|^2d\sigma_s .
\]
Substituting this into the estimate of Step~2 and using Young's
inequality for $(\nu E+G)U/\eta$, we obtain
\[
 \frac{\nu}{\eta^2} U^2\le C_s(\nu E^2+G^2/\nu),\qquad
 \frac{\nu}{\eta^2}\ge\sqrt{\nu L}.
\]
Taking the constant $c_s$ in $\gamma\le c_s\sqrt{\nu L}$ sufficiently small and using
Step~1, we obtain \eqref{engt:weak}.
\end{proof}

\begin{lemma}[Observation of the elliptic potential]\label{rw17:observation}
Let $u$ be the Dirichlet solution above, and let $v=T_D^{-1}u$. Then
\[
 \sqrt L \WeightedGradient(v)\lesssim_s G/\sqrt\nu .
\]
\end{lemma}
\begin{proof}
\emph{Step 1. Duality.} Let $c_1=r^{-s}\kappa^{3/2}/p$. As in Step~1 of the proof of Lemma~\ref{rw17:dirichlet},
we have
\[
 \WeightedGradient(v)\lesssim_s\sup_{\substack{\WeightedGradient(z)\le1\\z(1)=0}}
       \left|\int_0^1 u\bar z\,\kappa r^{1-2s}\,dr\right|.
\]
Indeed, $rc_1'/c_1=3L^2r^2/(2\kappa^2)-s$, and
$|rc_1'/c_1|/\kappa$ is bounded away from one for fixed $s$.

Let $z$ be such a function. On $I_r=[r-a_r,r]$ with
$a_r=r/(2\kappa(r))$, the radial variable is comparable to $r$, and
$\kappa$ is comparable to $\kappa(r)$. By the fundamental theorem of
calculus and averaging over $I_r$, we have
\begin{align*}
 |z(r)|^2&\le 2a_r^{-1}\int_{I_r}|z|^2+2a_r\int_{I_r}|z'|^2,\\
 r^{-2s}\kappa(r)^2|z(r)|^2
 &\lesssim \int_{I_r}\kappa(t)
       \bigl(k(t)^2|z(t)|^2+|z'(t)|^2\bigr)t^{1-2s}\,dt\le \WeightedGradient(z)^2\le1.
\end{align*}

\emph{Step 2. The critical band and the outer region.} Let $y=|r-R|$. On $y<2\eta$, by this pointwise bound and the
Cauchy--Schwarz inequality, we get
\[
 \int_{y<2\eta}|u z|\kappa r^{1-2s}\,dr
 \lesssim U\left(\int_{y<2\eta}r\,dr\right)^{1/2}
 \lesssim U\sqrt{\eta(R+\eta)}\lesssim G/\sqrt{\nu L},
\]
where the last inequality follows from \eqref{engt:weak} and $L\eta^3(R+\eta)=\nu$.
On the set where $r/\sqrt\kappa\lesssim\sqrt{\eta(R+\eta)}$,
we write $\kappa z=(r/\sqrt\kappa)(\sqrt\kappa kz)$ and obtain the same bound by
$\|\sqrt\kappa kz\|_s\le1$.

\emph{Step 3. The remaining set.} We take the inner product of the equation with
$b=\chi c_1^2z/\bar Q$ in $a\,dr$, where the smooth cutoff $\chi$
removes the two sets of Step~2. The dual norm of the derivative is
$\|K_*D_kb\|_{L^2(rdr)}$ with
$K_*=r^s p^2/\kappa^2$. The terms with a derivative of $z$, $c_1$ or the second cutoff
are bounded by $C\sup\sqrt\kappa/|Q|\lesssim1/\sqrt{\nu L}$,
since $|Q|\ge Ly(r+R)$ and $\sqrt\kappa\lesssim r/\sqrt{\eta(R+\eta)}$.
For the derivatives of $1/Q$ and of the cutoff in $y$, we use $K_*c_1^2|z|\le C$ and
\begin{equation}\label{engt:ints}
 \begin{aligned}
 \int_{y\ge\eta}\frac{r\,dr}{y^2(r+R)^2}&\lesssim[\eta(R+\eta)]^{-1},\\
 \int_{y\ge\eta}\frac{r^3\,dr}{y^4(r+R)^4}&\lesssim[\eta^3(R+\eta)]^{-1}.
 \end{aligned}
\end{equation}
Indeed, there are at most two values of $r$ for a given $y$. Since
$r\le r+R$ and $R+y\le2(r+R)$, the two integrals are at most
\[
 C\int_\eta^\infty\frac{dy}{y^2(y+R)}
 \le\frac{C}{\eta(\eta+R)},\qquad
 C\int_\eta^\infty\frac{dy}{y^4(y+R)}
 \le\frac{C}{\eta^3(\eta+R)} ,
\]
respectively. Since
$L^{-1}[\eta^3(R+\eta)]^{-1/2}=(\nu L)^{-1/2}$,
the weak formulation with $b$
bounds the remaining part by
$C(\nu E+G)/\sqrt{\nu L}$. By \eqref{engt:weak} and Step~2, we obtain the lemma.
\end{proof}

\begin{lemma}[Dirichlet graph and wall moment]\label{rw17:moment}
Let $v=T_D^{-1}u$ and $m=v'(1)$. Then
\begin{equation}\label{engt:graph}
 M(u,v)+B|m|\le C G/\sqrt\nu .
\end{equation}

\end{lemma}
\begin{proof}
By Lemma~\ref{rw17:dirichlet}, we have the bounds for the three terms with $u$, since
$\eta\le(\nu/L)^{1/4}$ and $\nu^{5/6}L^{2/3}\lesssim\sqrt\nu$.
By Lemma~\ref{rw17:observation}, we have the bound for $v$. It remains to estimate $m$.

\emph{Step 1. The kernel.} Let $J(r)=I_N(Lr)$. The function $h=rJ'(r)/J'(1)$ solves
$Th=0$ with $h(1)=1$, and therefore $m=\int_0^1 auh\,dr$.
The function $q=rJ'/J$ satisfies $r q'=\kappa^2-q^2$. By comparison with
$\kappa/2$ and $\kappa$, where the comparison with $\kappa$ starts from the power series at zero, we get
$\kappa\le rh'/h\le2\kappa$. With $\WallDistance=1-r$, we obtain
\[
 K_* h\lesssim e^{-cp\WallDistance},\qquad K_*(|h'|+kh)\lesssim p e^{-cp\WallDistance}.
\]
On the inner half, we use $h(r)\le h(1/2)(2r)^N$ to bound the negative powers of $r$.
If $h=h_0+\bar Q b$ with $b(1)=0$, by the equation, we have
\begin{equation}\label{engt:moment}
 |m|\le |\langle u,h_0\rangle_a|+C_sG\|K_*D_k b\|_{L^2(rdr)}.
\end{equation}

We consider three cases according to the largest term in $A$.

\emph{Step 2. Large $p$ and small $d$.} If $p\gtrsim\max(\delta^{-1},\sqrt{Ld/\nu})$, the norm of the kernel is
$O(p^{-1/2})$, and by $k\ge p$, we get $|m|\lesssim G/(\nu p^{3/2})$.

If $d\le C_0\delta$ and $p\lesssim\delta^{-1}$, we remove $\WallDistance<C_1\delta$
with $C_1>4(C_0+1)$. Since $u(1)=0$, this interval contributes at most
$C\delta^{3/2}G/\nu$. On the remaining interval,
$|Q|\gtrsim L\WallDistance$, and by \eqref{engt:moment} with $b=\chi h/\bar Q$,
the contribution is at most $CG(p\delta^{-1/2}+\delta^{-3/2})/L$.
Therefore, $|m|\lesssim G/\sqrt{\nu L}$.

\emph{Step 3. Large $d$.} It remains to consider the case where the wall value of the potential is the largest term. Let $H=(\nu/(Ld))^{1/2}$.
Then $d>C_0\delta$, $p\lesssim H^{-1}$ and $A\asymp H^{-1}$.
If $d\ge2$, then $|Q|\gtrsim Ld$ everywhere. We remove $\WallDistance\lesssim H$ by a cutoff and use $u(1)=0$ there.
The two parts are at most $CH^{3/2}G/\nu$ and
$CG(H^{-1/2}+\sqrt p+1)/(Ld)\lesssim H^{3/2}G/\nu$, respectively.

If $C_0\delta<d<2$, the same argument applies on $\WallDistance<d/8$,
where the derivative of the additional cutoff contributes $CG/(Ld^{3/2})$, which satisfies the same bound.
On $\WallDistance>d/16$, the kernel contains the factor $e^{-cpd}$.
By \eqref{engt:weak}, the critical band $y<2\eta$ contributes at most
$CG e^{-cpd}/\sqrt{\nu L}$. Outside it, by \eqref{engt:moment} and
\eqref{engt:ints}, the contribution is at most
$CG e^{-cpd}(1+p\eta+\eta/d)/\sqrt{\nu L}$.
Here $\eta\lesssim d$, since $\eta\lesssim\delta$ if $R\ge1/2$,
and $d$ is bounded below otherwise. The factor
$p\eta$ is bounded by the exponential after reducing $c$. Therefore, in the third case,
\[
 |m|\lesssim G\left[H^{3/2}/\nu+
        {\bf1}_{d<2}e^{-cpd}/\sqrt{\nu L}\right].
\]

\emph{Step 4. Conclusion.} We multiply these bounds by $B$. By
\[
 A\ge\delta^{-1},\qquad A\ge p,\qquad
 \frac{(\nu L)^{1/4}}{\sqrt\nu A}\le
 \frac{(L/\nu)^{1/4}}{(L/\nu)^{1/3}}\lesssim_{\ell_0}1,\qquad
 \nu^{5/6}L^{2/3}/\sqrt\nu=(\nu L^2)^{1/3}\lesssim1,
\]
we have $B\lesssim\sqrt\nu A^{3/2}$, which suffices in the first case. In the second case,
$A\asymp\delta^{-1}$, and therefore $B\lesssim\sqrt L$. In the third case,
$A\asymp H^{-1}$ and $BH^{3/2}/\nu\lesssim1/\sqrt\nu$.
For the exponential term with $d<2$, the three nonconstant
terms in $B/\sqrt L$ satisfy
\begin{align*}
 (\nu L)^{1/4}H^{-1/2}/\sqrt L&=d^{1/4},\\
 \sqrt\nu p H^{-1/2}/\sqrt L&=(\delta/d)^{3/4}pd,\\
 \nu^{5/6}L^{2/3}H^{-3/2}/\sqrt L
 &=(\nu L^2)^{1/12}(Ld)^{3/4}.
\end{align*}
Since $d>C_0\delta$, $L\le p$ and $\nu L^2\le2$, the product
$e^{-cpd}B/\sqrt L$ is bounded. This completes the proof of \eqref{engt:graph}.
\end{proof}

\begin{lemma}[Graph norm of a unit slope]\label{rw17:layer}
Let $(-\nu T+Q)U_b=0$ with $U_b(1)=1$, and let $V_b=T_D^{-1}U_b$. Then
\begin{equation}\label{engt:unit}
               M(U_b,V_b)/|V_b'(1)|\lesssim B .
\end{equation}

\end{lemma}
\begin{proof}
\emph{Step 1. The slope and the localization.} By \eqref{engwo:mass} on the Fourier line, we have
\begin{equation}\label{engt:cwz}
 |V_b'(1)|\ge c/A,\qquad
 \int_0^r |U_b(y)|^2y\,dy\le C A^{-1}e^{-cA(1-r)} .
\end{equation}
Indeed, $\lambda=1+(\omega+i\gamma)/l$, and $A_z\asymp A$ since
$\sqrt{\gamma/\nu}\lesssim(L/\nu)^{1/4}$.
These estimates agree with Propositions~5.1--5.2 and the proof of Lemma~6.1 in the arXiv version of \cite{CWZpipe}
(\href{https://arxiv.org/pdf/1910.14245v1\#page=41}{Section~5}
and \href{https://arxiv.org/pdf/1910.14245v1\#page=56}{Section~6}), where
$(\widehat\Delta_1,U,W)$ corresponds to $(T,U_b,V_b)$.

\emph{Step 2. The estimates for $U_b$.} Let $\chi$ be a cutoff equal to one on $r<1/2$ and to zero on $r>3/4$. With $b_T=a'/a$, writing the term with $U_b'$ as a derivative, we have
\begin{align*}
 (-\nu T+Q)(\chi U_b)
 &=(-2\nu\chi' U_b)'+\nu(\chi''-b_T\chi')U_b,\\
 \nu\|D_k(\chi U_b)\|_s
 &\lesssim_s\nu\|U_b\|_{L^2(1/2<r<3/4;rdr)}
 \lesssim\nu A^{-1/2}e^{-cA},
\end{align*}
where we used $|b_T|\le1/r$, $k\ge1$,
\eqref{engt:weak} and \eqref{engt:cwz}. On the outer half,
$k\lesssim p$. Therefore,
$\|U_b\|_s+p^{-1}\|kU_b\|_s\lesssim A^{-1/2}$.

For the derivative, let $b(r)=\psi(A(1-r))$ with
$\psi(0)=1$ and $\psi=0$ on $[2,\infty)$. Since
$A\ge\max\{p,\delta^{-1},\sqrt{|\omega|/\nu}\}$, on the support of $b$, we have
\[
 |Q|\le\gamma+|\omega|+4L/A\lesssim\nu A^2 .
\]
Let $\nu_0$ be sufficiently small so that $A\ge4$. Let
$f=(-\nu T+Q)b$, $g=0$ on $r<1-2/A$ and
$g(r)=\int_{1-2/A}^r f(y)dy$ otherwise. Then
\begin{align*}
 \|f\|_\infty&\lesssim\nu A^2,\qquad
 \|g\|_s\lesssim A^{-1/2}(2/A)\|f\|_\infty
                  \lesssim\nu A^{1/2},\\
 (-\nu T+Q)(U_b-b)&=-g',\qquad
 \|U_b'\|_s\le\|b'\|_s+C_s\nu^{-1}\|g\|_s\lesssim_s A^{1/2}.
\end{align*}
Here we applied \eqref{engt:weak} to $U_b-b$, which vanishes at the wall, and
no condition on the wall value of $g$ is needed.

\emph{Step 3. The estimate for $V_b$.} By \eqref{engt:cwz}, $\|\WallDistance U_b\|_{L^2(1/2,1)}\lesssim A^{-3/2}$.
By the duality in the proof of Lemma~\ref{rw17:observation} and Hardy's inequality at the wall,
$\|z/\WallDistance\|_{L^2(1/2,1)}\lesssim p^{-1/2}\WeightedGradient(z)$, we get
$\WeightedGradient(V_b)\lesssim\sqrt p\,A^{-3/2}$. Dividing by $|V_b'(1)|$, using the lower bound
in \eqref{engt:cwz} and $p\le A$, we obtain \eqref{engt:unit}.
\end{proof}

\subsection{The coupled stationary graph}
\begin{lemma}[Velocity forcing and scalar rough data]\label{rw18:rough}
Let $s=1/2$, $Q=z+il(1-r^2)$, $z=-\gamma+i\omega$,
$0\le\gamma\le c_s\sqrt{\nu L}$ and
\[
 W=T\Phi,\qquad S=(r\kappa^2)^{-1}(r\kappa^2\partial_r)'-k^2,\qquad
 c=4n^2/\kappa^2 .
\]
The stationary equations with a velocity force $F$ are
\begin{align}
 (\nu T-Q)W&=g+ilc\Phi+2\nu nlT\Omega,\nonumber\\
 (-\nu S+Q)\Omega&=\chi-2in\Phi/\kappa^2+2\nu nlW/\kappa^4,
 \qquad \Phi(1)=\Phi'(1)=\Omega(1)=0 .\label{engb:couple}
\end{align}

For $g=g_1'+g_2$, let $G=\|(g_1,g_2/k,Lr\kappa\chi)\|_s$.
Every such triple comes from a velocity force of norm at most
$C_sG$, and every velocity force gives a triple with $G\le C_s\|F\|_{\ForcingSpace_s}$.
The solution with the no-slip condition exists and satisfies
\begin{equation}\label{engb:spatial}
                    \nu\|\nabla_l V\|_{\VelocitySpace_s}\le C_s\|F\|_{\ForcingSpace_s}.
\end{equation}
\begin{equation}\label{engb:reverse}
 \|kW\|_s+L\|\kappa^2D_k\Omega\|_s\lesssim\|\nabla_lV\|_{\VelocitySpace_s}.
\end{equation}

In particular, $\nu(\|kW\|_s+L\|\kappa^2D_k\Omega\|_s)\le C_sG$.
\end{lemma}
\begin{proof}
\emph{Step 1. The estimate \eqref{engb:spatial} for smooth modes.} By Section~\ref{eng:atlas}, the five regions cover the Fourier line.
Regions I, II and IV are treated in Section~\ref{engout:section}, region III in Section~\ref{eic:section}
and region V in Section~\ref{engv:coupling}.
In the regions with mixed norms, the norm of a rough force is
bounded by $C\|F\|_{\ForcingSpace_s}$, since the Fourier multiplier and the wall
weight are bounded. By
\eqref{engrec:lapgraph}--\eqref{engrec:ell}, we obtain the
estimate for $\nu\|\nabla_lV\|_{\VelocitySpace_s}$. We take $c_s\le\epsilon_1$
and $\nu_0$ as in Lemma~\ref{rw20:constants} below, which uses only the
regional estimates. Indeed, $\lambda=1+z/(il)$ gives $|l\Im\lambda|=\gamma$.
This choice is uniform in $n,l,\nu$.

\emph{Step 2. Existence.} Let $n,l,\nu,z$ be fixed. Let $\mathcal V$ be the solenoidal
subspace of $H^1_0(D)^3$ in this mode, $\mathcal H$ its closure in $L^2$,
and $S_l$ the corresponding Dirichlet Stokes operator. On $\mathcal V$, the weak
form of the stationary equation is
$\langle(z-G_l)v,\varphi\rangle=(F,\varphi)$ for $\varphi\in\mathcal V$, with
\[
 z-G_l=(1+\nu S_l)+K_z,\qquad
 K_zv=\mathbb P_l\big[(z-1+il(1-r^2))v-2rv_r e_3\big],
\]
where $\mathbb P_l$ is the orthogonal projection onto $\mathcal H$.
The form of $1+\nu S_l$ is coercive on $\mathcal V$, and
$K_z:\mathcal V\to\mathcal V'$ factors through the compact embedding
$\mathcal V\hookrightarrow\mathcal H$. Therefore, $z-G_l$ is Fredholm of index
zero from $\mathcal V$ to $\mathcal V'$. If $v$ belongs to its kernel, then
$v$ belongs to the domain of the Stokes operator, since $K_zv\in\mathcal H$. Applying the stationary Stokes estimate in
Lemma~\ref{rw23:high} repeatedly, with the smooth lower-order terms
on the right-hand side, we see that $v$ is smooth, and by Step~1, $\nabla_l v=0$, so that $v=0$.
Therefore, $z-G_l$ is invertible, and by the Stokes regularity, it has a bounded inverse
on $\mathcal H$.

\emph{Step 3. General forces.} The axial component of a function $\varphi\in\mathcal V$ has the
angular index $n\ne0$, so that
\[
 \|r^{s-1}\varphi_3\|_2\le\|\varphi_3/r\|_2
 \le N^{-1}\|\nabla_l\varphi_3\|_2.
\]
Therefore, $|(F,\varphi)|\le C_{l,n}\|F\|_{\ForcingSpace_s}\|\varphi\|_{H^1_l}$
on $\mathcal V$, also if the axial component of $F$ belongs only
to the weighted space. By a cutoff near the axis and a
mollification of the radial coefficients, we obtain smooth $F_j\to F$ in $\ForcingSpace_s$.
The solutions $v_j$ converge in $\mathcal V$, and
by Step~1, we have
\[
 \nu\|\nabla_l(v_j-v_k)\|_{\VelocitySpace_s}\le C_s\|F_j-F_k\|_{\ForcingSpace_s}.
\]
The two limits agree in the sense of distributions, and we obtain
\eqref{engb:spatial} for the weak solution with the force $F$.

\emph{Step 4. The scalar triples.} Let $b=r^{-1}-2rL^2/\kappa^2$. For a given triple, let
\[
 F_r=i(g_2-bg_1)/(rk^2),\quad
 F_\theta=n g_1/\kappa^2+lr\chi,\quad
 F_z=lr g_1/\kappa^2-n\chi.
\]
Then $nF_\theta+lrF_z=g_1$,
$bg_1-ir k^2F_r=g_2$,
$(lrF_\theta-nF_z)/\kappa^2=\chi$ and
$\|F\|_{\ForcingSpace_s}\lesssim G$. Conversely, the norm $G$ of the triple of $F$
is bounded by $C\|F\|_{\ForcingSpace_s}$, since $|b|\le k$ and
$|n|,Lr\le\kappa$. Here the horizontal components have the indices $n\pm1$, and
the horizontal weight in $\ForcingSpace_s$ includes the term of order zero.

\emph{Step 5. Proof of \eqref{engb:reverse}.} Differentiating
$\kappa^2\Omega=lrV_\theta-nV_z$, we have
\[
 L\kappa^2|D_k\Omega|\lesssim L^2r|V_\theta'|
  +L^2\kappa|V_h|+L\kappa\bigl(|V_z'|+k|V_z|\bigr).
\]

For each horizontal index $j=n\pm1$, we have
$L^2\kappa\lesssim L(L^2r+L+j^2/r)$, also for $j=0$.
For the vorticity, we use
\[
kW=-i\kappa(\Delta_l V)_r+2nlk\Omega,\qquad
(\Delta_l V)_r=-ilV_z'-in\zeta/r-L^2V_r ,
\]
where $\zeta=\partial_1V_2-\partial_2V_1$ has the index $n$, and
$N\kappa/r\lesssim n^2/r+L^2r$.
In the term with $n\zeta$ we first project the Cartesian derivatives
onto order $n$, since their combination $\zeta$ has precisely this order.
For the axial derivatives the orders $j$ are $n,n\pm1$, so
$\kappa\le 1+|j|+Lr$ and
\[
 \big\|L\kappa(|V_z'|+k|V_z|)\big\|_s
 \lesssim L\|r^{-s}(1,Lr,\partial_\theta)\nabla_l V_z\|_2 .
\]
Finally, $N L k|\Omega|\le L\kappa^2 k|\Omega|$.
These inequalities prove \eqref{engb:reverse}. By \eqref{engb:spatial}, we obtain
$\nu(\|kW\|_s+L\|\kappa^2D_k\Omega\|_s)\lesssim G$.
By the approximation in Step~3, these identities also hold for the weak solution.
\end{proof}

\subsection{A zero-wall-value forcing estimate for the curvature equation}
\label{engb:curvature}
For the lift of the initial data, we need, in addition to \eqref{engb:spatial}, an estimate in terms of the derivative of the scalar force. Its proof uses both the operator $T^2$ and the wall condition on the slope.
Let $J(f)=\|\sqrt\kappa D_k f\|_s$ and $\tau=\nu/L$. By conjugation, we may assume $l=L$.
Let $\lambda=1+z/(il)$ and $\xi=\Re\lambda$.

\begin{proposition}[Curvature response to a force vanishing at the wall]\label{rw18:curvature}
For every regular solution of
\begin{equation}\label{engb:ray}
 -\tau TW+i(\lambda-r^2)W+ic\Phi=f,\qquad T\Phi=W,
 \quad f(1)=\Phi(1)=0
\end{equation}
with $W(1)=0$ or $\Phi'(1)=0$, we have $NJ(\Phi)\lesssim J(f)$.
If the term $ic\Phi$ is omitted and $\Phi'(1)=0$, then
$M(W,\Phi)\lesssim\sqrt L\,J(f)/N$, where $M$ is
the norm defined at the beginning of Section~\ref{engb:stationary}.
The constants are independent of $n,l,\nu$ on the given Fourier line.
\end{proposition}

\subsubsection{The scaled Dirichlet problem}

We first consider $W(1)=0$ without the curvature term. For $|\xi|\le2$, let
\begin{gather*}
 R=\max(\sqrt{|\xi|},\tau^{1/4}),\qquad d=\tau/R^4,\qquad h=d^{1/3},\\
 q=\lambda/R^2-\ScaledRadius^2,\qquad \ScaledRadius=r/R,\qquad K=\sqrt{N^2+L^2R^2}.
\end{gather*}
On $0<\ScaledRadius<B_*=1/R$, let
$m=\ScaledRadius^{-s}\sqrt{\kappa(R\ScaledRadius)}$, $k_{\ScaledRadius}=\kappa(R\ScaledRadius)/\ScaledRadius$, $D_{k,\ScaledRadius}=(\partial_{\ScaledRadius},k_{\ScaledRadius})$,
$w=R^2W(R\ScaledRadius)$, $v=\Phi(R\ScaledRadius)$ and $j=\|mD_{k,\ScaledRadius} f(R\ScaledRadius)\|=R^s J(f)$,
where the norms are taken in $\ScaledRadius\,d\ScaledRadius$. The rescaled equations are
$-dT_{\ScaledRadius}w+iqw=f(R\ScaledRadius)$ and $T_{\ScaledRadius}v=w$.

\begin{lemma}[Scaled resolvent and elliptic observation]\label{rw18:scaled}
For $|\xi|\le2$, $W(1)=0$ and $f(1)=0$, the solution without the curvature term satisfies
\begin{align}
 \sqrt h\|(1+\ScaledRadius)mw\|+\sqrt d\|mD_{k,\ScaledRadius}w\|&\lesssim j/\sqrt K,\nonumber\\
                  K\|mD_{k,\ScaledRadius}v\|&\lesssim j.\label{engb:scaled}
\end{align}
\end{lemma}
\begin{proof}
\emph{Step 1. The elliptic form.} Let $a_{\ScaledRadius}=\ScaledRadius/\kappa^2$ and $c_{\ScaledRadius}=\ScaledRadius^{-s}\kappa^{3/2}$, so that
$c_{\ScaledRadius}^2a_{\ScaledRadius}=m^2\ScaledRadius$. The logarithmic derivative of $c_{\ScaledRadius}$ divided
by $k_{\ScaledRadius}$ is $(3\vartheta/2-s)/\kappa$ with
$\vartheta=L^2R^2\ScaledRadius^2/\kappa^2$. Since $\kappa^{-1}=\sqrt{1-\vartheta}/N$, we have
\[
 \frac{|c_{\ScaledRadius}'|}{k_{\ScaledRadius}c_{\ScaledRadius}}
 \le\max\{s,\tfrac32\max_{0\le y\le1}y\sqrt{1-y}\}
 =\max\{s,1/\sqrt3\}=s_*<1 ,
\]
where the two terms correspond to the two signs of $3\vartheta/2-s$.
For $u$ with zero wall value, integrating by parts, we get
\[
 \Re(-T_{\ScaledRadius}u,c_{\ScaledRadius}^2u)_{a_{\ScaledRadius}}
 =\int\left(|(c_{\ScaledRadius}u)'|^2+
 \left[k_{\ScaledRadius}^2-|c_{\ScaledRadius}'/c_{\ScaledRadius}|^2\right]|c_{\ScaledRadius}u|^2\right)a_{\ScaledRadius}d\ScaledRadius
 \gtrsim_s\|mD_{k,\ScaledRadius}u\|^2 .
\]
Here the term with the derivative of $c_{\ScaledRadius}$ in the first square is bounded by $s_*k_{\ScaledRadius}c_{\ScaledRadius}|u|$.

\emph{Step 2. The case $dK^3\gtrsim1$.} Let $G_{\ScaledRadius}=dk_{\ScaledRadius}^2+|\Re q|$. If $\Re q=1-\ScaledRadius^2$, we
use a smooth approximation of its sign with the transition width
$\min(c_0,dK^2)$ in $\ScaledRadius^2-1$. In the transition annulus,
the potential is $O(dk_{\ScaledRadius}^2)$, and the derivative of this function is
$O(k_{\ScaledRadius})$, since $dK^3\gtrsim1$. We add a large multiple
of the real part to the imaginary part. If $\Re q=-1-\ScaledRadius^2$, the same argument
applies with the constant sign, and if $d=1$, the bounded
central region is controlled by $k_{\ScaledRadius}\ge1/\ScaledRadius$. In all cases, we obtain
\[
 \sqrt d\|mD_{k,\ScaledRadius}w\|+\|m\sqrt{G_{\ScaledRadius}}w\|
 \lesssim\|m f(R\ScaledRadius)/\sqrt{G_{\ScaledRadius}}\| .
\]
Indeed, by the Cauchy--Schwarz inequality, the source is bounded by the right-hand side times
$\|m\sqrt{G_{\ScaledRadius}}w\|$, and the term with $|\Im q|\le c_s\sqrt d$
is small. The first estimate then follows from $G_{\ScaledRadius}\gtrsim h(1+\ScaledRadius)^2$ and $k_{\ScaledRadius}^2G_{\ScaledRadius}\gtrsim K$.
Here the second inequality follows from $dK^4\gtrsim K$ near $\ScaledRadius=1$ and from $k_{\ScaledRadius}^2|\Re q|\gtrsim K$ away from the
critical annulus (or from $dk_{\ScaledRadius}^4$ in the
central region for $d=1$). By duality with functions $b$ such that $\|mD_{k,\ScaledRadius} b\|\le1$ and $b(B_*)=0$
and Step~1, we obtain the second estimate.

\emph{Step 3. The case $Kh\ll1$: the estimate for $w$.} Here $d<1$, so $\Re q=\pm1-\ScaledRadius^2$. For the negative sign, use the constant multiplier $-1$ in the imaginary part. In fact,
\[
 G_{\ScaledRadius}\ge1+\ScaledRadius^2,\qquad
 k_{\ScaledRadius}^2G_{\ScaledRadius}\ge
 (N^2/\ScaledRadius^2+L^2R^2)(1+\ScaledRadius^2)\ge K^2 .
\]
Thus the estimate in Step~2 applies without the restriction on $dK^3$, both to the source and to the dual test function. It remains to treat $\Re q=1-\ScaledRadius^2$. Let $\eta(\CriticalCoordinate/h)$ be a smooth even function of
$\CriticalCoordinate=\ScaledRadius^2-1$ which vanishes for $|\CriticalCoordinate|<h$ and equals one
for $|\CriticalCoordinate|>2h$. We compare $w$ with $u=\eta f(R\ScaledRadius)/(iq)$.
Both vanish at the wall. On the fixed critical annulus, by the
one-dimensional trace inequality at the length $1/K$, we have
$\|mf(R\cdot)\|_\infty\lesssim j/\sqrt K$.
Integrating $\CriticalCoordinate^{-2}$ and $\CriticalCoordinate^{-4}$ off $|\CriticalCoordinate|<h$ gives
\[
 \sqrt h\|(1+\ScaledRadius)mu\|+\sqrt d\|mD_{k,\ScaledRadius}u\|+
 h^{-1/2}\|m(1-\eta) f(R\ScaledRadius)\|\lesssim j/\sqrt K.
\]
Here the term with the derivative of $f$ uses $\sqrt d/h=\sqrt h\le K^{-1/2}$,
the term of order zero in $D_{k,\ScaledRadius}$ uses $Kh\le1$, and
outside the critical annulus, we use $k_{\ScaledRadius}|q|/(1+\ScaledRadius)\gtrsim\sqrt K$.

The function $w-u$ has the sources $(1-\eta)f$ and $dT_{\ScaledRadius}u$.
By the real part and the imaginary part with a sign function of transition width $h$,
we bound $\sqrt d\|mD_{k,\ScaledRadius}(w-u)\|+\sqrt h\|(1+\ScaledRadius)m(w-u)\|$.
Indeed, the squared mass in $|\CriticalCoordinate|<2h$ is bounded by the mass in a neighboring annulus
and $Ch^2$ times the squared norm of the gradient there, where $h\cdot h^2=d$, and on $\ScaledRadius>2$, the sign function gives
the mass with the weight $\ScaledRadius^2$. Therefore, a source supported in the core contributes at most
$Ch^{-1/2}$ times its $L^2$ norm, and a divergence source at most
$Cd^{-1/2}$ times its dual norm. This proves the first estimate.

\emph{Step 4. The case $Kh\ll1$: the estimate for $v$.} Let $\|mD_{k,\ScaledRadius}b\|\le1$ and $b(B_*)=0$. In the core, we use
$\|mb\|_\infty\lesssim K^{-1/2}$ and the bound for $w$. Outside the core, we
divide $b$ by $\bar q$ in the equation. The diffusion term
is bounded by
\[
Cj\sqrt{d/K}\,(h^{-1}+K^{-1/2}h^{-3/2})\lesssim j/K .
\]
In the source term on $|\CriticalCoordinate|<c/K$, we use $\ScaledRadius\,d\ScaledRadius=d\CriticalCoordinate/2$. Let
$\epsilon=\Im(\lambda/R^2)$, so that
$q=-\CriticalCoordinate+i\epsilon$, and let $F(\CriticalCoordinate)=m^2 f(R\ScaledRadius)\bar b$, extended by zero beyond a finite wall, where $f$ and $b$ vanish. By the two trace estimates and the local
$H^1$ bounds, $|F(\CriticalCoordinate)-F(0)|\le
Cj K^{-1/2}\sqrt{|\CriticalCoordinate|}$. Since $\eta$ is even, we have
\begin{align*}
 \int_{-c/K}^{c/K}\eta(\CriticalCoordinate/h)\frac{\CriticalCoordinate}{\CriticalCoordinate^2+\epsilon^2}\,d\CriticalCoordinate&=0,\\
 \int_{-c/K}^{c/K}\frac{|\epsilon|}{\CriticalCoordinate^2+\epsilon^2}\,d\CriticalCoordinate&\le\pi
 \quad(\epsilon\ne0),\\
 \int_{|\CriticalCoordinate|<c/K}\frac{|F(\CriticalCoordinate)-F(0)|}{|\CriticalCoordinate|}\,d\CriticalCoordinate
 &\lesssim jK^{-1/2}\int_0^{c/K} y^{-1/2}dy\lesssim j/K .
\end{align*}
Here $|F(0)|\lesssim j/K$, and for $\epsilon=0$, the even part vanishes,
since the cutoff removes a neighborhood of zero. On $|\CriticalCoordinate|\ge c/K$, we use $k_{\ScaledRadius}^2|q|\gtrsim K$.
By duality and Step~1, we obtain the second estimate.
\end{proof}

For $|\xi|>2$, take $R=1$. With $\Re q=\xi-r^2$, the constant sign gives
\[
 \sqrt\tau\|\sqrt\kappa D_k W\|_s
 +\sqrt{|\xi|}\|\sqrt\kappa W\|_s
 \lesssim |\xi|^{-1/2}\|\sqrt\kappa f\|_s
 \le \frac{J(f)}{p\sqrt{|\xi|}} .
\]
Testing $T\Phi=W$ as in Step~1 and using $k\ge p$ now gives
$J(\Phi)\lesssim J(f)/(p^2|\xi|)$.

\subsubsection{Curvature in the auxiliary Dirichlet problem}
\begin{lemma}[Exterior energy on an expanding scaled interval]\label{rw18:tail}
Consider a sequence of Dirichlet solutions with the curvature term on
$(0,B_*)$ as in Lemma~\ref{rw18:scaled}, where $K$ is bounded, $j\to0$,
$\|mD_{k,\ScaledRadius}v\|=1$, and $\nu$ and the constant of the spectral strip tend to
zero. If $B_*\to\infty$, each weak limit has a finite unweighted gradient
energy on $\ScaledRadius>2$. If $v\to0$ strongly in the gradient norm on compact
annuli, then
\[
   \lim_{M\to\infty}\limsup \|mD_{k,\ScaledRadius}v\|_{\ScaledRadius>M}=0 .
\]
\end{lemma}
\begin{proof}
\emph{Step 1. Compactness.} We apply Lemma~\ref{rw18:scaled} to $f(R\ScaledRadius)-icv$.
Since $|c|+|c'|/k_{\ScaledRadius}\lesssim1$, the left-hand side of the first estimate is uniformly bounded.
Passing to a subsequence, we assume that $N$, $LR$, $d$, $\Re\lambda/R^2$ and $B_*$ converge.
The functions $v$ converge locally in weighted $L^2$ and uniformly on
compact annuli by one-dimensional compactness, where the mass on $\ScaledRadius<e$
is at most $Ce$, since $k_{\ScaledRadius}\ge1/\ScaledRadius$. The limiting spectral
parameter is real.

\emph{Step 2. The tail estimate.} For $M>4$, let $\chi_M$ be a cutoff with $\chi_M=0$ for $\ScaledRadius<M/2$ and $\chi_M=1$ for $\ScaledRadius>M$.
On its support, dividing the equation by $iq$, we obtain the elliptic operator
\[
 -T_{\ScaledRadius}+\frac{c}{\ScaledRadius^2-\lambda/R^2},\qquad
 \Re\frac{c}{\ScaledRadius^2-\lambda/R^2}>0 .
\]
We take the weighted inner product with $\chi_M^2v$. For the source, we use
$1/\ScaledRadius\le k_{\ScaledRadius}$ for both factors, and for the diffusion term,
$|(1/q)'|\lesssim \ScaledRadius^{-3}$. The terms with $\chi_M'$ are supported
in $M/2<\ScaledRadius<M$. Therefore,
\[
 \|mD_{k,\ScaledRadius}v\|_{\ScaledRadius>M}^2\lesssim
 j+M^{-2}d\|mD_{k,\ScaledRadius} w\|\|mD_{k,\ScaledRadius}v\|+\|mD_{k,\ScaledRadius}v\|_{M/2<\ScaledRadius<M}^2 .
\]
If the gradients converge to zero on compact annuli, we first take the
upper limit along the sequence for fixed $M$. The first and last terms
vanish, and $d\|mD_{k,\ScaledRadius} w\|\|mD_{k,\ScaledRadius}v\|$ is bounded by
\eqref{engb:scaled} and the normalization. Letting $M\to\infty$, we obtain the estimate for the tail.

\emph{Step 3. The unweighted energy of the limit.} We
solve the limiting exterior equation on $\ScaledRadius>2$ with the trace of $v$
at $\ScaledRadius=2$ in the homogeneous gradient space with the norm in $\ScaledRadius\,d\ScaledRadius$. The corresponding
multiplier is $\kappa$, and
\[
 \frac{|\ScaledRadius\kappa'/\kappa|}{\kappa}=\frac{\vartheta}{\kappa}<1
 \quad\text{uniformly}.
\]
This gives the coercivity. After division by $q$, the diffusion term
belongs to the dual of this space, since $\ScaledRadius^{-2}/m$ and
$\ScaledRadius^{-3}/(k_{\ScaledRadius}m)$ are bounded, and if $d\to0$, it vanishes
locally in the limit.

This solution also has a finite weighted gradient energy, since
$m^2=\ScaledRadius^{-2s}\kappa\lesssim1$ on $\ScaledRadius>2$ by the boundedness of $LR$ and
$s\ge1/2$. The difference between it and the weak limit
has zero trace at $\ScaledRadius=2$ and solves the homogeneous exterior equation, so that
it vanishes by the weighted coercivity. The inner products over the exterior region
are justified by radial cutoffs and $1/\ScaledRadius\le k_{\ScaledRadius}$.
\end{proof}

\begin{lemma}[Uniqueness for the limiting Rayleigh equation]\label{rw18:raylimit}
Let $\Lambda\ge0$, $\kappa_*^2=N^2+\Lambda^2\ScaledRadius^2$,
$a_*=\ScaledRadius/\kappa_*^2$, $k_*=\kappa_*/\ScaledRadius$, $c_*=4N^2/\kappa_*^2$,
$T_*=a_*^{-1}(a_*\partial_{\ScaledRadius})'-k_*^2$ and
$Y_0=\xi_*-\ScaledRadius^2$ with $\xi_*\ne0$. Let $v$ be regular on $(0,B)$ with
$B\le\infty$, and suppose that $Y_0T_*v+c_*v=0$ outside the zeros of $Y_0$, that
$v=0$ at each positive zero in $(0,B]$, that $v\in H^1$ locally
across an interior zero and up to a zero at a finite wall, and that $v(B)=0$
if $B<\infty$. If $B=\infty$, suppose that
$\int_2^\infty (|v'|^2+k_*^2|v|^2)\ScaledRadius\,d\ScaledRadius<\infty$. Then $v=0$.
\end{lemma}
\begin{proof}
On each component of $\{Y_0\ne0\}$, let $v=Y_0 b$.
Since $a_*Y_0'=-2\ScaledRadius^2/\kappa_*^2$, we have
$(a_*Y_0')'=-4N^2\ScaledRadius/\kappa_*^4=-a_*c_*$. Therefore,
\begin{align*}
 0&=a_*\bigl(Y_0T_*v+c_*v\bigr)\\
  &=(a_*Y_0^2b')'+Y_0\bigl[(a_*Y_0')'+a_*c_*\bigr]b
       -a_*k_*^2Y_0^2b
   =(a_*Y_0^2b')'-a_*k_*^2Y_0^2b .
\end{align*}
At a zero of $Y_0$, by $v=0$ and the $H^1$ bound,
$|v/Y_0|\lesssim |Y_0|^{-1/2}$. By the equation for $v$, we get the
one-sided $W^{2,q}$ regularity for $1<q<2$. In particular, $v'$
and $b$ are bounded there, and
$Y_0^2b'=Y_0v'-Y_0'v\to0$. Therefore, in the inner product
with $b$, the boundary term at the zero vanishes. The boundary terms at the axis and at
a finite wall vanish by the regularity and by $v(B)=0$.
If $B=\infty$, we use a cutoff at $\ScaledRadius=M$ with the derivative $O(1/M)$.
On its support, $|Y_0'/Y_0|\lesssim1/\ScaledRadius\le k_*$ and $a_*\le \ScaledRadius$,
so that the error tends
to zero by the assumption on the energy. We obtain $\int a_*Y_0^2(|b'|^2+k_*^2|b|^2)\,d\ScaledRadius=0$ on
each component, and therefore $v=0$.
\end{proof}

\begin{lemma}[Curvature with zero wall vorticity]\label{rw18:dircurv}
For \eqref{engb:ray} with $W(1)=0$, the Dirichlet inverse exists and satisfies
\[
 KJ(\Phi_D)\lesssim J(f)\quad (|\xi|\le2),\qquad
 NJ(\Phi_D)\lesssim J(f)\quad(\xi\in\mathbb R).
\]
\end{lemma}
\begin{proof}
\emph{Step 1. Reduction to bounded $K$.} For $|\xi|\le2$, we apply
\eqref{engb:scaled} with $f(R\ScaledRadius)-icv$ in place of $f(R\ScaledRadius)$ and use $\|mD_{k,\ScaledRadius}(cv)\|\lesssim\|mD_{k,\ScaledRadius}v\|$.
For sufficiently large $K$, the term with $v$ is at most half of the left-hand side, and the estimate follows.
For bounded $K$, we argue by contradiction with a normalized sequence
as in Lemma~\ref{rw18:tail}. At a finite outer endpoint, $v$ satisfies the
Dirichlet condition, and at infinity, we use the energy bound of that lemma.

\emph{Step 2. The case $\lim d>0$.} Since $d$ is bounded below, \eqref{engb:scaled} and $T_{\ScaledRadius}v=w$ give local compactness of
$w$ and of $D_{k,\ScaledRadius} v$ in $L^2$ on annuli. We take the inner product of the limiting
equation with $w$ in $\ScaledRadius\,d\ScaledRadius$. The real part of the curvature
term vanishes, since $c\ScaledRadius\,d\ScaledRadius$ is a constant times the
measure in which $T_{\ScaledRadius}$ is self-adjoint. With an outer cutoff, the error of the curvature term tends to
zero by the unweighted energy bound in Lemma~\ref{rw18:tail}, and the error of the diffusion
term is $O(M^{2s-2})$ by
$\|mD_{k,\ScaledRadius}w\|+\|(1+\ScaledRadius)mw\|\lesssim1$ and $m\ge \ScaledRadius^{-s}$.
For $\vartheta=\Lambda^2\ScaledRadius^2/(N^2+\Lambda^2\ScaledRadius^2)$, with
$\Lambda=\lim LR$, integrating by parts, we have
\begin{align*}
 -\Re\!\int (T_{\ScaledRadius}w)\bar w\,\ScaledRadius\,d\ScaledRadius
 &=\int\left(|w'|^2+[k_{\ScaledRadius}^2-\vartheta'/\ScaledRadius]|w|^2\right)\ScaledRadius\,d\ScaledRadius,\\
 \frac{\vartheta'}{\ScaledRadius k_{\ScaledRadius}^2}
 &=\frac{2\vartheta(1-\vartheta)^2}{N^2}\le\frac8{27},
\end{align*}
where we integrated $2\Re\int\vartheta w'\bar w\,d\ScaledRadius$ by parts, and
the compact cutoffs justify the outer endpoint. Since the real part
of the limiting equation is zero, we get $w=0$, and by the elliptic
uniqueness, $v=0$. Near zero, the localized elliptic estimate bounds the
energy in the core by $Ce\|mw\|_{\ScaledRadius<2e}$ and terms on an adjacent annulus.
Together with the tail estimate in Lemma~\ref{rw18:tail}, this contradicts the normalization.

\emph{Step 3. The case $d\to0$: the critical value.} In this case, $h=d^{1/3}\to0$ and $\Re q=\pm1-\ScaledRadius^2$.
On any compact annulus away from the zeros of $\Re q$, dividing the equation by $q$, we obtain the strong
convergence of $w$ in the dual of the local gradient space. By the elliptic
coercivity, $D_{k,\ScaledRadius}v$ converges strongly there. If $\Re q=-1-\ScaledRadius^2$, there is no zero, and if $\Re q=1-\ScaledRadius^2$,
the only zero is $\ScaledRadius=1$.

Write $x=\ScaledRadius$ and $f_R(x)=f(Rx)$. For the positive sign we need a local
dissipation estimate even when the critical point tends to the wall.
Take a real cutoff $\zeta$ equal to one on $x<M$, zero on $x>2M$, with $|\zeta'|\lesssim M^{-1}$. If the endpoints $B_*$ are bounded, take $\zeta=1$ on the whole interval. Testing with $\zeta^2w$ in $x\,dx$ gives
\begin{align*}
 d\,\Re(-T_xw,\zeta^2w)
 &=\Re(f_R,\zeta^2w)+\Im q\,\|\zeta w\|^2
     +\Im(cv,\zeta^2w),\\
 |(f_R,\zeta^2w)|
 &=\left|\int a_x\kappa^2\zeta^2 f_R\overline{T_xv}\,dx\right|
 \lesssim_M j\|mD_{k,x}v\|=o(1),\\
 \Im(cv,\zeta^2w)
 &=-8N^2\Im\int a_x\zeta\zeta'v\overline{v'}\,dx .
\end{align*}
Here $a_x=x/\kappa^2$ and $f_R(B_*)=0$. The last identity uses $cx=4N^2a_x$. In particular, the flux vanishes identically for bounded endpoints, on either side of $x=1$. The spectral shift and the
cutoff in the diffusion term contribute, respectively,
\[
 O(\sqrt d/h)=O(h^{1/2}),\qquad
 O(M^{2s-2}\sqrt{d/h})=O(M^{2s-2}h).
\]
For fixed $M$, both tend to zero, and the boundary flux of the curvature term converges on
the annulus of the cutoff. Letting then $M\to\infty$, by the unweighted exterior
energy in Lemma~\ref{rw18:tail}, the limiting flux vanishes.
At a finite outer wall, we use the boundary condition directly. Therefore, on every
fixed critical annulus, the localized real part and the
bound for the mass give
\[
 \sqrt d\,\|D_{k,\ScaledRadius}w\|_{\rm crit}=o(1),\qquad
 \sqrt h\,\|w\|_{\rm crit}=O(1),\qquad
 \|w\|_{L^\infty(\rm crit)}=o(h^{-1}),
\]
where the last bound follows by one-dimensional interpolation.

If $x=1$ lies strictly inside the limiting interval, we take the inner product with a smooth
bump of integral one and width $h$ in $\CriticalCoordinate=\ScaledRadius^2-1$, whose derivative has the
$L^2$ norm $O(h^{-3/2})$. The diffusion term and the transport term
tend to zero, since
\[
 d\,h^{-3/2}\|D_{k,\ScaledRadius}w\|_{\rm crit}=o(1),\qquad
 (h+|\Im q|)\|w\|_{L^\infty(\rm crit)}=o(1).
\]
Here we used $\sqrt d\,h^{-3/2}=1$ and $|\Im q|\lesssim\sqrt d$.
Therefore, the limit of $f(R\ScaledRadius)-icv$ vanishes at $\ScaledRadius=1$.
Since $j\to0$ and $c(1)>0$, the limit of $v$ vanishes there. If $B_*\to1$, the zero extension satisfies
\[
 |v(1)|\le |B_*-1|^{1/2}\|v'\|_{L^2(1/2,3/2)}\longrightarrow0 .
\]
This avoids a test function crossing the wall.

\emph{Step 4. The case $d\to0$: strong convergence.}
First identify the weak limit $v_*$ on $(0,B)$, $B=\lim B_*$. Step~3 gives
\[
 Y_0T_*v_*+c_*v_*=0\quad(Y_0\ne0),\qquad
 v_*=0\quad\text{at each positive zero of }Y_0=\lim\Re q .
\]
At the axis the indicial roots are $\pm N$ and $\|m k_xv\|\le1$
excludes the singular branch. The zero extensions at a finite wall are
locally bounded in $H^1$ away from zero, so $v_*(B)=0$ for $B<\infty$.
For $B=\infty$ the exterior energy is finite by Lemma~\ref{rw18:tail}.
Lemma~\ref{rw18:raylimit} therefore gives $v_*=0$.

Fix $M>4$ and take the cutoff $\zeta$ of Step~3. We show that
\[
 \int_0^{B_*}m^2w\,\overline{\zeta^2v}\,x\,dx=o(1).
\]
For the positive sign set $y=x^2-1$ and use the even cutoff $\eta(y/h)$
of Lemma~\ref{rw18:scaled}. The part with $1-\eta$ and the diffusion term
after division by $iq$ on the support of $\eta$ are bounded by
\[
 C_M h\|w\|_{L^\infty(\mathrm{crit})}
 +C_M d h^{-3/2}\|D_{k,x}w\|_{\mathrm{crit}}
 +C_M d\|mD_{k,x}w\|=o(1).
\]
Indeed, $\zeta^2v$ has bounded weighted gradient, and on the critical
annulus it is bounded in $L^\infty$ and
$\|\partial_x(\eta/q)\|_2\lesssim h^{-3/2}$.
For the source put $F(y)=m^2(f_R-icv)\overline{\zeta^2v}$ and extend by
zero across a finite wall. On $|y|<e<1/4$ the uniform $H^1$ bound gives
$|F(y)-F(0)|\lesssim\sqrt{|y|}$ and $F(0)\to0$. Since $x\,dx=dy/2$,
the odd part of $\eta/q$ integrates to zero and
\[
 \left|\int_{-e}^e \frac{\eta(y/h)F(y)}{-y+i\Im q}\,dy\right|
 \le \pi|F(0)|+C\int_0^e y^{-1/2}dy .
\]
On $|y|\ge e$, $x\le2M$, the source pairing tends to zero by local
weighted $L^2$ convergence, including at the axis where
$\|mv\|_{x<a}\le a\|mk_xv\|$. Letting $e\downarrow0$ proves the claim.
For the negative sign, $|q|\ge1+x^2$, and the same calculation uses
$\eta=1$ without a critical annulus.

Testing $-T_xv=-w$ with $\zeta^2v$ in the weighted form of
Lemma~\ref{rw18:scaled}, we use $c_x=x^{-s}\kappa(Rx)^{3/2}$ and
$|c_x'/c_x|\le k_x$ to bound the cross term by
\[
 2\int_0^{B_*}a_x|c_xc_x'\zeta\zeta'|\,|v|^2\,dx
 \le\epsilon\|mk_x\zeta v\|^2+C_\epsilon\|m\zeta'v\|^2 .
\]
Absorbing the first term gives
\[
 \|mD_{k,x}(\zeta v)\|^2
 \lesssim \left|\int_0^{B_*}m^2w\overline{\zeta^2v}\,x\,dx\right|
           +\|m\zeta'v\|^2=o(1).
\]
Now Lemma~\ref{rw18:tail} rules out loss of gradient energy at infinity,
contradicting the normalization.

\emph{Step 5. Large $|\xi|$ and existence.} With $R=1$ the fixed-sign estimate following Lemma~\ref{rw18:scaled} gives
\[
 p^2|\xi|J(\Phi_D)\lesssim J(f)+J(\Phi_D),\qquad |\xi|>2.
\]
For $p^2|\xi|$ sufficiently large we absorb the second term. Otherwise
$p$ and $|\xi|$ are bounded, $d=\tau\to0$ and $|\Re q|\ge1$.
The compactness argument of Steps~3--4 applies on $(0,1)$ without a critical annulus.

At fixed parameters the substitution $\Phi=r^N v$ gives the leading
operator $-\tau P^2$ with $v(1)=Pv(1)=0$ in Appendix~\ref{seriesI:fredholm}.
The terms of order at most two are compact from the indicated $H^3$ domain
to the lifted dual. Every kernel vector is smooth by alternating the two
Dirichlet equations. The estimate thus gives injectivity, and the Fredholm
alternative gives existence.
\end{proof}

\subsubsection{The slope correction}

Let $e=|1-\xi|$, $\delta=\tau^{1/3}$ and $A=p+\delta^{-1}+\sqrt{e/\tau}$.

\begin{lemma}[Energy on a wall collar with a fixed sign]\label{rw18:collarsign}
Let $p\delta\le1$ and $pe>C_0$ with $C_0$ sufficiently large,
let $m_0=\min(e,1)$, and let $0\le b\le1$ be supported in
$1-r<m_0/8$ with $|b'|\le C/m_0$. If $W(1)=0$ and
\[
 -\tau TW+i(\lambda-r^2)W=S_0,
\]
then, in the norms with respect to $dr$ on this collar, we have
\[
 \|bW\|_2\lesssim e^{-1}\|bS_0\|_2+
          \frac{\sqrt{\tau/e}}{m_0}\|W\|_{2,\operatorname{supp}b'} .
\]
\end{lemma}
\begin{proof}
On the support of $b$, $|r^2-1|\le2(1-r)<e/4$. Therefore, $\xi-r^2$ has a constant sign
$\sigma$, and $\sigma(\xi-r^2)\ge3e/4$. We also have $a=p^2r/\kappa^2\asymp1$
there. Let $(\ ,\ )_a$ denote the inner product in $a\,dr$.
Since $W(1)=0$, integrating by parts, we have
\begin{align*}
 (-TW,b^2W)_a
 &=\|bW'\|_a^2+\|bkW\|_a^2+E_b,\\
 E_b&=2\int_0^1 a\,bb'W'\bar W\,dr,\qquad
 2|E_b|\le\tfrac12\|bW'\|_a^2+8\|b'W\|_a^2 .
\end{align*}
We take the inner product of the equation with $b^2W$ and add the real part and $\sigma$ times the imaginary part. The term with $\Im\lambda$
is bounded by $|\Im\lambda|\le c_s\sqrt\tau\le e/4$, since
$e>C_0/p\ge C_0\delta$ and $\tau\le1$. Therefore,
\begin{align*}
 \tfrac12\tau\|bD_k W\|_a^2+\tfrac12 e\|bW\|_a^2
 &\le 2\|bS_0\|_a\|bW\|_a+8\tau\|b'W\|_a^2\\
 &\le \tfrac14 e\|bW\|_a^2+4e^{-1}\|bS_0\|_a^2
                 +8\tau\|b'W\|_a^2 .
\end{align*}
Moving the first term on the right-hand side to the left and taking the square root, we obtain the lemma.
\end{proof}

\begin{lemma}[Slope moment for a smooth Dirichlet source]\label{rw18:strongmoment}
Let $p\delta\le1$. For the problem with $W(1)=0$, with or
without the curvature term, we have
\begin{equation}\label{engb:strongmoment}
 |\Phi_D'(1)|\lesssim
 \begin{cases}J(f)/p,&pe\le C_0,\\ J(f)/(p^2 e),&pe>C_0 .\end{cases}
\end{equation}
\end{lemma}
\begin{proof}
\emph{Step 1. The integral formula.} For the equation with the curvature term, let $S_0=f-ic\Phi_D$. By
Lemma~\ref{rw18:dircurv}, $J(S_0)\lesssim J(f)$. Without the
curvature term, let $S_0=f$.
Let $H$ be the regular solution of $TH=0$ with $H(1)=1$.
By Green's formula and Step~1 of the proof of Lemma~\ref{rw17:moment}, we have
\[
 \Phi_D'(1)=\int_0^1aHW_D\,dr,\qquad
 |H|+p^{-1}|H'|\lesssim e^{-cp(1-r)}
 \quad (r>1/2),\qquad a=p^2r/\kappa^2 .
\]
If the critical radius is comparable to one, then $K\asymp p$, and by
\eqref{engb:scaled}, we have
\[
 \sqrt\delta\|W_D\|_{2,\rm wall}
   +\sqrt\tau\|D_k W_D\|_{2,\rm wall}\lesssim J(S_0)/p .
\]

\emph{Step 2. The case $pe\le C_0$: the diffusion term.} First suppose $e\le1/4$ and localize to the outer annulus as specified in Step~3. Let $\CriticalCoordinate=r^2-\xi$ and $\epsilon=\Im\lambda$.
We remove $1-r<2\delta$ and $|\CriticalCoordinate|<2\delta$ by smooth cutoffs.
Each of these two parts is at most $C\sqrt\delta\|W_D\|_{2,\rm wall}$.
In the remaining part, we divide the kernel by $\overline{i(\lambda-r^2)}$ and use the equation.
The $L^2$ norm of the derivative of this quotient is at most
$C(\delta^{-3/2}+p\delta^{-1/2})$, so that the diffusion term is bounded by
\[
 C\frac{J(S_0)}p\sqrt\tau(\delta^{-3/2}+p\delta^{-1/2})
 = C\frac{J(S_0)}p(1+p\delta).
\]

\emph{Step 3. The case $pe\le C_0$: the source term.} In the source term, we first restore the part of the kernel removed by the wall cutoff outside $|\CriticalCoordinate|<\delta$.
By $S_0(1)=0$ and $\|S_0'\|_{2,\rm wall}\lesssim J(S_0)/\sqrt p$,
this changes the term by at most
$C\delta^{-1}J(S_0)\int_0^{2\delta}\sqrt{y/p}\,dy
 \lesssim J(S_0)/p$.

On the collar, we write $aH\,dr=B(\CriticalCoordinate)d\CriticalCoordinate$ with $B=p^2H/(2\kappa^2)$,
$|B|\lesssim1$ and $|B'|\lesssim p$. Let $F=B S_0$ there, extended
by zero beyond the wall. By the definition of $J$ and one-dimensional interpolation, we have
\[
 \|S_0\|_{2,\rm wall}\lesssim J(S_0)p^{-3/2},\qquad
 \|S_0\|_{\infty,\rm wall}\lesssim J(S_0)/p ,
\]
and for $|\CriticalCoordinate|<c/p$,
\begin{align*}
 |F(\CriticalCoordinate)-F(0)|&\lesssim J(S_0)(\sqrt{|\CriticalCoordinate|/p}+|\CriticalCoordinate|),\\
 \int_{|\CriticalCoordinate|<c/p}\frac{|F(\CriticalCoordinate)-F(0)|}{|\CriticalCoordinate|}\,d\CriticalCoordinate
 &\lesssim J(S_0)\int_0^{c/p}(p^{-1/2}y^{-1/2}+1)\,dy
 \lesssim J(S_0)/p .
\end{align*}
For the constant $F(0)$, the integral of the odd part of the kernel with
the even cutoff vanishes, and the remaining kernel has the $L^1$ norm at most
$\pi$, as in the proof of Lemma~\ref{rw18:scaled}. On the remaining set, $|\CriticalCoordinate|^{-1}\lesssim p$
and
\[
p\|H\|_{2,\rm wall}\|S_0\|_{2,\rm wall}
\lesssim p\cdot p^{-1/2}J(S_0)p^{-3/2}=J(S_0)/p .
\]
To specify the localization in Steps~2 and~3, take first $e\le1/4$ and multiply $H$ by a smooth cutoff equal to one for $r\ge 4/5$ and zero for $r\le 3/4$. This contains the entire critical band in the pipe for small $\delta$. For the complementary kernel $H_i$, integration by parts gives
\[
 \left|\int aH_iW_D\,dr\right|
 \le J(\Phi_D)
 \left(\int_0^1\frac{a^2|D_k H_i|^2}{\kappa r^{1-2s}}\,dr\right)^{1/2}
 \lesssim e^{-cp}J(\Phi_D)
\]
by the kernel bounds in Lemma~\ref{rw17:moment}.
If $e>1/4$ and $pe\le C_0$, then $p\le4C_0$. On $1-r<1/64$ the potential has fixed sign and $|\xi-r^2|\ge1/8$. With a fixed cutoff $b$ supported there and equal to one on $1-r<1/128$, the proof of Lemma~\ref{rw18:collarsign} gives
\[
 \|bW_D\|_2\lesssim\|bS_0\|_2+\sqrt\tau\|W_D\|_s
 \lesssim J(S_0).
\]
Indeed, $|\Im\lambda|\le c_s\sqrt\tau\ll1/8$, and
$\tau^{1/4}\|W_D\|_s\lesssim J(S_0)$ by \eqref{engb:scaled} and the fixed-sign bound. The complementary kernel is estimated as above. Since $p$ is bounded, this gives the required $CJ(S_0)/p$.

\emph{Step 4. The case $pe>C_0$.} Let $b_w$ be a function as in
Lemma~\ref{rw18:collarsign} with $b_w=1$ on $1-r<m_0/32$. In this lemma, the source term is bounded by
$e^{-1}\|b_w S_0\|_2\lesssim J(S_0)/(p^{3/2}e)$.
For small $e$, we use the bound for $W_D$ in Step~1 in the term with $b_w'$. Its ratio to the bound for the
source term is at most
\[
 \frac{\sqrt{\tau/e}}{e}\,
 \frac{J(S_0)}{p\sqrt\delta}\,
 \frac{p^{3/2}e}{J(S_0)}
 =\frac{p\delta}{\sqrt{pe}}\lesssim1 .
\]
For $e\gtrsim1$, we choose a second function of this type which equals one on the support
of $b_w'$ and apply the same lemma twice. Since $m_0\asymp1$ and
$\tau/e\lesssim1$, we get
\[
 \|b_wW_D\|_2\lesssim
 \frac{J(S_0)}{p^{3/2}e}+\frac{\tau}{e}\|W_D\|_s .
\]
By $\tau^{1/4}\|W_D\|_s\lesssim J(S_0)/N$ and
$p\delta\le1$, the ratio of the last term to the first is at most
$C\tau^{3/4}p^{3/2}/N\lesssim1$. In both cases, by the Cauchy--Schwarz inequality, the outer part of the integral is at most $\|H\|_{2,\rm wall}\|b_wW_D\|_2\lesssim J(S_0)/(p^2 e)$.
For the inner part, take $H_i=(1-b_w)H$ in the preceding integration by parts. If $m_0<1$, then $pm_0>C_0$, while $p\ge1$ for $m_0=1$. Hence $|b_w'|\lesssim m_0^{-1}\lesssim p$ and on $r>1/2$ the square of the kernel norm is bounded by
\[
 C p^{-1}\int_{m_0/32}^{1/2}p^2e^{-cpy}\,dy\lesssim e^{-c'pm_0}.
\]
On $r<1/2$ the kernel bounds of Lemma~\ref{rw17:moment} give $O(e^{-c'p})$. This yields $C e^{-cp\min(e,1)}J(\Phi_D)$.
For bounded $\xi\ge1/2$, we use $K\asymp p$, and otherwise, the missing powers of $p$ are bounded by means of $e^{-cp}$.
For large $|\xi|$, we also use
$J(\Phi_D)\lesssim J(S_0)/(p^2|\xi|)$ by the fixed-sign estimate
following Lemma~\ref{rw18:scaled}, with $|\xi|\asymp e$.
This completes the proof of \eqref{engb:strongmoment}.
\end{proof}

\begin{lemma}[Response with zero slope and without curvature]\label{rw18:purestrong}
The solution of \eqref{engb:ray} without the term $ic\Phi$ and with $\Phi'(1)=0$ satisfies
\[
               M(W,\Phi)\lesssim(\sqrt L/N)J(f).
\]
\end{lemma}
\begin{proof}
\emph{Step 1. The Dirichlet part.} If $\tau p^4\ge N$, we apply
Lemmas~\ref{rw17:moment} and~\ref{rw17:layer} with
$\|f/k\|_s\le J(f)/(p^2\sqrt N)$. Let $\tau p^4<N$, so that $p\delta\le1$.
For the Dirichlet part, after scaling \eqref{engb:scaled} back, we have
\[
 R\sqrt h\,\|\sqrt\kappa W_D\|_s+
 \sqrt\tau\,\|\sqrt\kappa D_k W_D\|_s\lesssim J(f)/\sqrt K .
\]
Here $R\sqrt h=\tau^{1/6}R^{1/3}\ge\tau^{1/4}$, and
$\tau^{5/6}L\lesssim\sqrt\tau$ by $\tau L^3\le2$.
By $N\le\min(\kappa,K)$ and the second estimate in
\eqref{engb:scaled}, we get
$M(W_D,\Phi_D)/\sqrt L\lesssim J(f)/N$ for $|\xi|\le2$.
For $|\xi|>2$, we use the estimate for a constant sign with $R=1$.

\emph{Step 2. The correction.} To remove the wall slope, we add
$-\Phi_D'(1)$ times the homogeneous solution with unit slope.

By \eqref{engt:cwz} and the estimates in the proof of Lemma~\ref{rw17:layer}, the three terms of $M/\sqrt L$ with the vorticity of this solution
are at most
$C(\tau^{1/4}A^{1/2}+\sqrt\tau p A^{1/2}
+\tau^{5/6}LA^{3/2})$, and the term with its potential is at most $C\sqrt{p/A}$.
After multiplication by
\eqref{engb:strongmoment}, each product is bounded by $CJ(f)/N$.
Indeed, for the term with $A^{3/2}$ and $pe\ge1$, the ratio to $J(f)/N$
is at most $CN\tau^{1/12}L p^{-2}e^{-1/4}
\le CN\tau^{1/12}L p^{-7/4}\lesssim1$ by $\tau L^3\le2$, and
for $pe\le C_0$, we use $A\lesssim(p\tau)^{-1/2}$ and obtain the
same bound. For the first term, we use $p\delta\le1$, and for the second,
$N\le p$. This completes the proof of the lemma.
\end{proof}

\begin{proof}[Proof of Proposition~\ref{rw18:curvature}]
The estimate for $W(1)=0$ is Lemma~\ref{rw18:dircurv}, and
the estimate for $\Phi'(1)=0$ without the curvature term is Lemma~\ref{rw18:purestrong}. It remains to consider $\Phi'(1)=0$ with the term $ic\Phi$.

For large $N$, by Lemma~\ref{rw18:purestrong}, the curvature term is at most $C/N$ times the left-hand side.
For bounded $N$ and sufficiently large $\tau p^4$, the estimate for rough sources
gives instead the factor
$C/(\sqrt\tau p^2\sqrt N)<1/2$. In both cases, the estimate implies injectivity. The clamped realization in
Lemma~\ref{seriesI:clamped-domain} has index zero, since the terms of
order at most two are compact from $H^3$ to the lifted dual.
For a kernel vector $Pv\in H^1$ and $P(Pv)$ is a smooth linear combination of $Pv,v$.
Dirichlet regularity, using the scalar boundary value of $Pv$ as a lift, then gives smoothness by iteration.
Thus the clamped inverse exists in both cases.

In the remaining case, $N$ and $\tau p^4$ are bounded,
and $p\delta\le1$ for small $\nu$. Let $(W_b^0,\Phi_b^0)$ be the homogeneous solution without the curvature term with
unit wall value, and add the solution of the problem with the curvature term, with the source $-ic\Phi_b^0$ and zero wall value of $W$.
By \eqref{engb:strongmoment}, the slope of the latter is at most
$C J(\Phi_b^0)/p\lesssim Cp^{-1/2}A^{-3/2}$, while
the slope of $\Phi_b^0$ is at least $c/A$ in absolute value by \eqref{engt:cwz}.
Since the ratio $C/\sqrt{pA}$ tends to zero uniformly as $\nu\to0$,
the slope of the homogeneous solution with the curvature term is
nonzero. Dividing by it, we see that the norm $J$ of the potential with unit wall slope is at most $C\sqrt{p/A}$. Together with \eqref{engb:strongmoment}, this proves the
estimate for \eqref{engb:ray} with $\Phi'(1)=0$. This construction also defines the
inverse with the curvature term which is used below.
\end{proof}

\begin{lemma}[Stationary toroidal estimate for a force vanishing at the wall]\label{seriesI:stationary-swirl}
Let \((\nu H+Q)u=g\) with \(u(1)=g(1)=0\), where
\[
 u=\kappa o,\qquad g=\kappa F,\qquad
 H=-\kappa S\kappa^{-1}
   =-\partial_r^2-r^{-1}\partial_r+k^2
       +\frac{L^2(2N^2+L^2r^2)}{\kappa^4}.
\]
On the Fourier line, as in the preceding estimates, let
\(a=r^{-s}\kappa\), \(m=r^{-s}\kappa^{3/2}\) and
\(J_0=\|mD_k g\|_{L^2(r\,dr)}\). Then
\[
 (\nu L)^{1/4}\|au\|_2+\sqrt\nu\|aD_k u\|_2+
 \nu^{1/6}L^{1/3}\|rau\|_2\lesssim J_0/(N\sqrt L).
\]
In particular, \(\sqrt\nu L\|\kappa^2D_k o\|_s
 \lesssim (\sqrt L/N)\|\kappa^{5/2}D_k F\|_s\).
\end{lemma}
\begin{proof}
By conjugation take $l=L$. For $|\xi|\le2$ use the variables of
Lemma~\ref{rw18:scaled}. If $|\xi|>2$ put $R=1$, $d=\tau$,
$h=d^{1/3}$ and $K=p$. Write $x=r/R$ and set
\[
 m_x=x^{-s}\kappa(Rx)^{3/2},\qquad U(x)=LR^2u(Rx),\qquad
 H_x[b(R\cdot)](x)=R^2(Hb)(Rx).
\]
Then $U(B_*)=g(RB_*)=0$ and
\[
 (dH_x+iq)U=g(Rx),\qquad
 \|m_xD_{k,x}[g(R\cdot)]\|_{L^2(x\,dx)}=R^sJ_0 .
\]
The potential of $H_x$ is $k_x^2+V_x$ with $0\le V_x\le2k_x^2$.
For $\vartheta=L^2R^2x^2/\kappa(Rx)^2$,
\[
 \frac{|m_x'|}{k_x m_x}=\frac{|3\vartheta/2-s|}{\kappa(Rx)}
 \le\max(s,1/\sqrt3)<1 .
\]
Thus the real part of $(H_xU,m_x^2U)_{x\,dx}$ controls
$\|m_xD_{k,x}U\|^2$. The comparison argument in Steps~2--3 of
Lemma~\ref{rw18:scaled} applies with this form, since $V_x$ is real and
$|(V_x b,m_x^2 z)|\le2\|m_xk_x b\|\|m_xk_x z\|$.
For $|\xi|>2$ use the constant sign of $\Re q$.
Changing variables back gives
\begin{align*}
 \sqrt h\|(1+x)m_xU\|+\sqrt d\|m_xD_{k,x}U\|
 &\lesssim R^sJ_0/\sqrt K,\\
 \sqrt L\sqrt h\|(R+r)mu\|_2+\sqrt\nu\|mD_k u\|_2
 &\lesssim J_0/\sqrt{LK}.
\end{align*}
Since $R\sqrt h=\tau^{1/6}R^{1/3}\ge\tau^{1/4}$,
$\sqrt h=\tau^{1/6}R^{-2/3}\gtrsim\tau^{1/6}$,
$a\le m/\sqrt N$ and $K\ge N$, this gives the first estimate.
The second one follows from \(J_0\lesssim\|\kappa^{5/2}D_k F\|_s\) and
\(\kappa^2|D_k o|\lesssim\kappa|D_k u|\), where we use
\(|\kappa'/\kappa|\le k\).
\end{proof}

\subsection{Assembly on the Fourier line}
Let $\PoloidalSize=M(W,\Phi)$ and $\ToroidalSize=\sqrt\nu L\|\kappa^2D_k\Omega\|_s$.

\begin{lemma}[Rough and strong sources in the coupled resolvent]\label{rw18:coupled}
Let $s=1/2$, and add $g_0$ and $\chi_0$ with
$g_0(1)=\chi_0(1)=0$ to the right-hand sides of \eqref{engb:couple}. For the triple of Lemma~\ref{rw18:rough}
and these two additional sources, we have
\begin{equation}\label{engb:spectralxy}
 \PoloidalSize+\ToroidalSize\lesssim\nu^{-1/2}G+
        \frac{J(g_0)}{N\sqrt L}
        +\frac{\sqrt L}{N}\|\kappa^{5/2}D_k\chi_0\|_s .
\end{equation}
\end{lemma}
\begin{proof}
\emph{Step 1. The coupling terms.} The term $2\nu nlT\Omega$ in $g$ is a divergence source, since
\[
 T\Omega=(\Omega')'+b\Omega'-k^2\Omega,\qquad
 \nu^{-1/2}\|(2\nu nl\Omega',2\nu nl(b\Omega'-k^2\Omega)/k)\|_s
 \lesssim \ToroidalSize/N .
\]
The term $2\nu nlW/\kappa^4$ in $\chi$ contributes at most
$C\sqrt\nu\|kW\|_s/N$ to $\nu^{-1/2}G$, since
$NL^2r^2/\kappa^4\le1/(4N)$.

\emph{Step 2. The rough sources.} By \eqref{engb:spatial}--\eqref{engb:reverse},
$\ToroidalSize\lesssim\nu^{-1/2}G$. Let $\Psi$ be the solution of the scalar
problem without curvature, with $\Psi(1)=\Psi'(1)=0$ and with the source $g+2\nu nlT\Omega$.
By Lemmas~\ref{rw17:moment} and~\ref{rw17:layer}, we have
$M(T\Psi,\Psi)\lesssim\nu^{-1/2}G$.
Let $D_\Phi=\Phi-\Psi$ and $\mathcal L_0=(\nu T-Q)T$.
Since $\mathcal L_0\Psi=g+2\nu nlT\Omega$, the function $D_\Phi$ satisfies the same boundary conditions and
\[
 (\mathcal L_0-ilc)D_\Phi=ilc\Psi,\qquad
 \mathcal L_0D_\Phi=ilc(\Psi+D_\Phi).
\]
Both right-hand sides vanish at the wall. The multiplication by $c=4n^2/\kappa^2$
is bounded in $J$, since $|c|+|c'|/k\lesssim1$. By conjugation, we may
assume $l=L$. Dividing the first
equation by $-L$, we obtain \eqref{engb:ray}, and
by Proposition~\ref{rw18:curvature}, we get
\[
 NJ(D_\Phi)\lesssim J(c\Psi)\lesssim J(\Psi).
\]
By the estimate without curvature for the second equation, we have
\[
 M(TD_\Phi,D_\Phi)
 \lesssim \frac{\sqrt L}{N}\{J(\Psi)+J(D_\Phi)\}
 \lesssim M(T\Psi,\Psi)/N .
\]
Adding the estimates for $\Psi$ and $D_\Phi$, we get $\PoloidalSize+\ToroidalSize\lesssim\nu^{-1/2}G$, also for
$N=1$. (In this argument, we do not divide by $1-C_s/N$.)

\emph{Step 3. The sources $g_0$ and $\chi_0$.} We first solve the system \eqref{engb:couple} without the viscous coupling terms. Let $(\Phi_1,W_1,\Omega_1)$ be its solution, and let $X_1$ and $Y_1$ be the corresponding values of $\PoloidalSize$ and $\ToroidalSize$. The first equation is the scalar equation with curvature, and by Proposition~\ref{rw18:curvature} and the estimate without curvature, we have
$X_1\le C J(g_0)/(N\sqrt L)$. Applying Lemma~\ref{seriesI:stationary-swirl} to
$\chi_0-2in\Phi_1/\kappa^2$, we get
\[
Y_1\le C\sqrt L\|\kappa^{5/2}D_k\chi_0\|_s/N+C\sqrt L J(\Phi_1) .
\]
The remainder solves the full coupled system with the sources
$2\nu nlT\Omega_1$ and $2\nu nlW_1/\kappa^4$.
By Steps~1 and~2, it is bounded by $C(X_1+Y_1)/N$.

This completes the proof of \eqref{engb:spectralxy}. In the last step, the source
with $W_1$ is used in the estimate for rough sources, where its
wall trace can be nonzero.
\end{proof}

\section{Assembly in the physical variables}\label{seriesI:assembly}

The regional estimates have been proved for smooth regular modes. In this section, we
choose the common strip, recover the pressure and the physical wall
traces, and compare the regional norms with the norm in
\eqref{seriesI:graph}.

\begin{lemma}[A uniform spectral strip at low axial frequencies]\label{rw20:constants}
Set $s=1/2$ and $\sigma=1/8$. There are constants $0<c_0<1/4$, $C_0>8$ and $\epsilon_1,\nu_0>0$, depending only on $\ell_0$, for which the hypotheses of the regional estimates for the flat no-slip problem hold on the respective rows of Lemma~\ref{rw05:cover} whenever
\[
 L=|l|\ge\ell_0,\qquad 0<\nu\le\nu_0,\qquad \nu L^2\le2,\qquad
 |l\Im\lambda|\le\epsilon_1\sqrt{\nu L}.
\]
The constants are uniform in the overlaps of the regions in Lemma~\ref{rw05:cover}.
\end{lemma}
\begin{proof}
\emph{Step 1. Regions III and V.} In Region V, we first fix the cutoff between bounded and large frequencies and then the width $c_0$ of the wall interval, as in Sections~\ref{engvp:section} and~\ref{engv:section}. For Region III, let
\[
 K=(n^2+L^2R^2)^{1/2},\qquad
 d=\left(\frac{\nu}{LR^4}\right)^{1/3},\qquad x_0=\nu L^3 .
\]
In the first parameter range of Region III, we have $R\ge\nu L^2$ and $x_0\ge C_0$, and in the second, $R^2\ge C_0\sqrt{\nu/L}$. Therefore,
\begin{align*}
 R\ge\nu L^2&\quad\Longrightarrow\quad
 LR\ge x_0,\quad d^3\le\frac{\nu}{L(\nu L^2)^4}=x_0^{-3},\\
 R^2\ge C_0\sqrt{\nu/L}&\quad\Longrightarrow\quad
 R^4\ge C_0^2\nu/L,\quad d\le C_0^{-2/3}.
\end{align*}
Let $C_I$ be the norm of the clamped inverse in Proposition~\ref{rw09:clamped}. In the proof of Proposition~\ref{rw09:coupled}, the volume contribution to the coefficient of the unknown interior norm is at most
\[
 C_I\begin{cases}
 C(K^{-1/2}+K^{-1}),& K>M,\\
 C_M(\sqrt{Kd}+Kd),& K\le M .
 \end{cases}
\]
We first fix $M$ such that $C_I C(M^{-1/2}+M^{-1})<1/8$, which suffices for $K>M$. We then choose $C_0>M$. In the first range, we have
\[
 K\ge LR\ge x_0\ge C_0>M,
\]
so that $K\le M$ is only possible in the second range. There, $d\le C_0^{-2/3}$, and therefore $\sqrt{Kd}\le\sqrt M\,C_0^{-1/3}$ and $Kd\le MC_0^{-2/3}$. Taking $C_0$ sufficiently large, we get
\[
 C_I C_M(\sqrt{Kd}+Kd)
 \le C_I C_M\big(\sqrt M\,C_0^{-1/3}+M C_0^{-2/3}\big)<1/8 .
\]
The wall correction is proportional to $Rd$. Since $R\le1$, $d\le x_0^{-1}\le C_0^{-1}$ in the first range and $d\le C_0^{-2/3}$ in the second, it is also at most $1/8$ of the left-hand side after increasing $C_0$. The estimates in Region II hold for every fixed $C_0$.

\emph{Step 2. The common strip.} We take the bounds for $n\ne0$ from the following table. Reflection in a diameter of the disk changes $n$ to $-n$ and reverses the sign of the azimuthal component, preserving the Cartesian norms. It therefore suffices to use the estimates for $n\ge1$.
\begin{center}
\renewcommand{\arraystretch}{1.24}
\begin{tabularx}{\linewidth}{@{}l X l@{}}
\toprule
Region & Radial problem & No-slip estimates \\
\midrule
I & Left spectral tails & Proposition~\ref{rw10:leftphys} \\
II & Axis and adjoining spectrum & Proposition~\ref{rw10:axcoupled}, Lemma~\ref{rw10:axwallcorrection} \\
III & Interior critical circle & Proposition~\ref{rw09:coupled} \\
IV & Wall layer and exterior spectrum & Proposition~\ref{rw10:wallphys} \\
V & Critical circle approaching the wall & Theorem~\ref{rw13:coupling} \\
\bottomrule
\end{tabularx}
\end{center}
For $n=0$ we use Proposition~\ref{rw10:leftphys} in I and the estimates in Section~\ref{engax:sec} in II--V. The first branch of I is stated in a strip of width proportional to $\mu$, but there
\[
 \frac{\sqrt{\nu L}}{\mu}=(\nu L^3)^{-1/2}\le\tfrac12 .
\]
In II the imaginary part must satisfy $|\Im\lambda|\le c\sqrt{t_0}$, which is precisely the common restriction after division by $L$. In III,
\[
 \frac{|\Im\lambda|}{R^2}\le\epsilon_1\sqrt{t_0/R^4},
 \qquad tJ^3=\mu/R\le1 .
\]
In IV and V the upper bound on $|l\Im\lambda|$ already has the required scale. We now take $\epsilon_1$ no larger than the smallest admissible strip constant and decrease $\nu_0$ to meet the finitely many viscosity restrictions, including $(\nu_0/\ell_0)^{1/3}<c_0$. This order of choice is important since the constants in II may depend on $C_0$.
\end{proof}

\begin{lemma}[Recovery of the physical wall traces]\label{der:frozen-wall-trace}
For $s=1/2$, the regional bounds for the gradient and the Hessian, together with the estimate for the wall trace in Region V, control $\nu\|(\partial_rv_h,\Delta_l\Phi)\|_{H_l^{1/2}(\partial D)}$.
\end{lemma}
\begin{proof}
\emph{Step 1. The trace inequality in I--IV.} Let the angular order $n$ be fixed, and let $p=1+|n|+L$ and $I=[1-h,1]$ with
$h\asymp p^{-1}$. In Region III, we choose $I$ disjoint from the critical
cutoff. In I and IV we take $\rho=1$. In II and III let $p_n=(n^2+L^2)^{1/2}\asymp_{\ell_0}p$. The wall-weight calculation in Lemma~\ref{rw15:mixed} gives
\[
 \int_I\rho^{-2}\,dr\le |I|+
 \begin{cases}
 p_n^{-1}(t_0p_n^2)^{s/2}, &\text{in II if }t_0p_n^2<1,\\
 p_n^{-1}, &\text{in III if }t_0p_n^3<1,\\
 0,&\text{otherwise}
 \end{cases}
 \lesssim h .
\]
The same bound holds after any of the finitely many Cartesian shifts in the angular order.
For $g\in H^1(I)$, averaging the identity $g(1)=g(x)+\int_x^1 g'(r)\,dr$ over $x\in I$ and using the Cauchy--Schwarz inequality, we get
\begin{align*}
 |g(1)|&\le h^{-1/2}\|g\|_{L^2(I)}
       +\Big(\int_I\rho^{-2}dr\Big)^{1/2}\|\rho g'\|_{L^2(I)},\\
 \sqrt p\,|g(1)|&\lesssim p\|g\|_{L^2(I)}+\|\rho g'\|_{L^2(I)} .
\end{align*}

\emph{Step 2. The traces.} The divergence equation in cylindrical coordinates is $(rv_r)'=-\partial_\theta v_\theta-ilr v_3$.
At $r=1$, by the no-slip condition, $(rv_r)'(1)=0$, so that $v_r'(1)=0$ and $\Phi(1)=\Phi'(1)=0$. Therefore, $\Delta_l\Phi(1)=\Phi''(1)$. Differentiating the divergence equation and using $v_3(1)=0$, we obtain
\[
 \Delta_l\Phi(1)=-i(rv_r)''(1)
  =i(\partial_\theta\partial_r v_\theta+il\partial_r v_3)(1).
\]
We apply Step~1 to $(1+|n|)\partial_r v_h$ (in polar components)
and to $L\partial_r v_3$. The two terms on the right-hand side have the weights
\[
 \begin{array}{c|cc}
 &\text{first derivatives}&\text{second derivatives}\\ \hline
 h &p(1+|n|)\lesssim_{\ell_0} 1+n^2+L^2&\rho(1+|n|)\\
 3 &pL=L(1+|n|+L)&\rho L .
 \end{array}
\]
The first column is controlled by $\|\nabla_l v\|_{\VelocitySpace_s}$ and the second by the regional Hessian norm. Indeed, on $I$ all the Cartesian orders $j$ of these derivatives satisfy $|j-n|\le3$, so
\[
 1+n^2+L^2\lesssim_{\ell_0} j^2/r+L+rL^2,\qquad
 pL\lesssim L(1+|j|+Lr).
\]

\emph{Step 3. Region V.} Here $p^{-1}$ may exceed the distance to the critical circle.
Use the boundary terms of Theorem~\ref{rw13:coupling} and Proposition~\ref{rw14:Vphysical} directly.
Let $p_*=(\max(1,n^2)+L^2)^{1/2}$ and $q=p_*+d^{-1}$. For $n\ge1$ put
$u=v_\theta-iv_r$ and $W=T\Phi$. For $n=0$ put $u=v_\theta$ and $W=rw$ in the notation of Section~\ref{engax:sec}.
By Lemma~\ref{rw06:traces}, in both cases
\[
 |\partial_r v_h(1)|=|u'(1)|,\qquad \Delta_l\Phi(1)=W(1).
\]
Since $q\ge p_*\asymp p$ and $p_*\ge1$, we get
\[
 \nu\sqrt p\,|(\partial_r v_h,\Delta_l\Phi)(1)|
 \lesssim \nu\sqrt q\big(p_*|u'(1)|+|W(1)|\big).
\]
Reflection gives the same bound for $n<0$. Summing the squared estimates with
$\|d\|_{H_l^{1/2}}^2\asymp\sum_np|d_n|^2$ proves the assertion.
\end{proof}

\begin{proof}[Assembly of Theorem~\ref{seriesI:main}]
\emph{Step 1. The mixed estimate and the velocity gradient.}
Work first with a smooth solution in a single polar mode. Let $\mathcal B_{\ForcingSpace}$ denote the rough norm of Section~\ref{engfr:section}. In I and IV it is the usual force norm. In the other regions the wall cutoff and the one-sided Fourier multiplier are bounded by one, so that
\[
 \mathcal B_{\ForcingSpace}(F)\lesssim\|F\|_{\ForcingSpace}.
\]
In each data decomposition take the differentiable sources equal to zero. The estimates of Lemma~\ref{rw20:constants} and the velocity identities in Section~\ref{engrec:section} give
\[
 \nu\mathcal B_{\ForcingSpace}(\Delta_l v)\lesssim\|F\|_{\ForcingSpace}.
\]
For $n\ne0$ use Lemma~\ref{rw06:lap}, with~\eqref{engrec:lapgraph} in the spin variables and the estimate following~\eqref{engrec:twist} in the variables $(W,\omega)$. For $n=0$ use~\eqref{engrec:ax}, namely
$(\Delta_l v)_r=iw$, $(\Delta_l v)_\theta=Bv_\theta$ and
$lr(\Delta_l v)_3=-(rw)'$ in the notation of Section~\ref{engax:sec}. In particular, $Lr$ in the axial force norm cancels the denominator $lr$.

Applying~\eqref{engrec:ell} \emph{before} removing the multipliers yields
\[
 \nu\|\nabla_l v\|_{\VelocitySpace_{1/2}}+
 \nu\mathcal B_{\ForcingSpace}(\nabla_l^2v)
 \lesssim\nu\mathcal B_{\ForcingSpace}(\Delta_l v)
 \lesssim\|F\|_{\ForcingSpace}.
\]
Only the Hessian in this estimate still carries the regional weights.

\emph{Step 2. Removing the weights from the Hessian.}
For the symbol of Section~\ref{engfr:section} one has
\[
 m(\eta)\ge\frac{K}{(K^2+D_*^2)^{1/2}}
 \ge 2^{-1/2}\min(1,K/D_*).
\]
In III use $K=(1+n^2+L^2R^2)^{1/2}$, and in V use $K=dq$ with $d=1-\Re\lambda$ and $q=p_n+d^{-1}$. Hence
\[
 \frac{K}{D_*}\gtrsim
 \begin{cases}
 LR(t_0/R^4)^{1/3}=\mu^{1/3}R^{-1/3},&\text{in III},\\
 q t_0^{1/3}\ge \mu^{1/3},&\text{in V}.
 \end{cases}
\]
In III and V the wall weight is bounded below by
$\min(1,(t_0q^3)^{1/4})\ge\min(1,\mu^{1/4})$, where $q=p_n$ in III. In II,
\[
 \mu^2=(\nu L)(\nu L^3)\le C_0t_0p_n^2,\qquad
 \rho\ge\min(1,(t_0p_n^2)^{(1-s)/4})
 \gtrsim_{C_0}\mu^{1/3},
\]
since $s=1/2$ and $0<\mu\le2$. These lower bounds hold also with $n$ replaced by any shifted order. On each weighted Cartesian entry $g$ we use Plancherel in the critical variable, with the corresponding area factor, and obtain
\[
 \mu^{1/3}\|g\|_2
 \lesssim \|\rho(1-\chi)g\|_2+\|\chi g\|_M .
\]
Here $\chi=0$ in I, II and IV. Summing these inequalities gives
$\nu\mu^{1/3}\|\nabla_l^2v\|_{\ForcingSpace}\lesssim\|F\|_{\ForcingSpace}$.

\emph{Step 3. The function $\Phi$ in Region I.} We use the interpolation inequality
\[
 \|w\Phi\|_2^2+\|w\Omega\Phi\|_2^2
 \le \|rw\Phi\|_2\big(\|w\Phi/r\|_2+\|w\Omega^2\Phi/r\|_2\big).
\]
Indeed, by the Cauchy--Schwarz inequality, $\|w\Phi\|_2^2\le\|rw\Phi\|_2\|w\Phi/r\|_2$, and the second bound follows in the same way from
\[
\int |\Omega\Phi|^2d\theta
=-\Re\int\bar\Phi\,\Omega^2\Phi\,d\theta .
\]
Since $i\Phi=rv_r=\PlanePoint\cdot v_h$, $\Omega \PlanePoint=\PlanePoint^\perp$ and $\Omega\PlanePoint^\perp=-\PlanePoint$, we have
\[
 i\Omega^2\Phi=-\PlanePoint\cdot v_h+2\PlanePoint^\perp\cdot\Omega v_h+\PlanePoint\cdot\Omega^2v_h,
 \qquad \Omega^2v_h=\PlanePoint^\perp\cdot D_{\PlanePoint}\Omega v_h .
\]
Writing $J\PlanePoint=\PlanePoint^\perp$, we have
$D_{\PlanePoint}\Omega f=\Omega D_{\PlanePoint} f+J^\top D_{\PlanePoint} f$ for each scalar component $f$. Thus
\begin{align*}
 L\|w(\Phi,\Omega^2\Phi)/r\|_2
 &\lesssim L\|w(v_h,\Omega v_h)\|_2
       +L\|rwD_{\PlanePoint}\Omega v_h\|_2\\
 &\lesssim_{\ell_0}\|l^2 v_h\|_Z
       +\|D_{\PlanePoint}(ilv_h)\|_Z
 \lesssim_{\ell_0}\|\nabla_l^2v\|_Y ,
\end{align*}
where we used $r\le1$ and $L\ge\ell_0$. Therefore,
\[
 \nu L^2\|(w\Phi,w\Omega\Phi)\|_2^2
 \lesssim (L\|rw\Phi\|_2)(\nu\|\nabla_l^2v\|_Y).
\]
Here both factors are bounded by $C\|F\|_{\ForcingSpace}$ by~\eqref{engout:leftgraph-est}, with the ordinary Hessian in Region I. Taking the square root gives the first and third terms of the $Z$ norm. For the second term, we use $\sqrt\nu L\le\sqrt2$.

\emph{Step 4. The function $\Phi$ in Regions II--V.}
For a scalar $\phi$, inequality~\eqref{engfr:hardy}, $rw\le1$ and $|\Omega\phi|\le r|D_{\PlanePoint}\phi|$ give
\[
 \|\phi\|_Z\lesssim_{\ell_0}\|\nabla_l\phi\|_2 .
\]
In II the coefficient of $\|\nabla_l\Phi\|_2$ in the regional estimate is at least $\nu t_0^{-1/2-s/4}$, by the definition of $E_a$ for $n\ne0$ and by~\eqref{engax:IIregional} for $n=0$. At $s=1/2$ the required ratio is
\[
 \frac{\sqrt\nu L}{\nu t_0^{-1/2-s/4}}
   =\sqrt L\,t_0^{s/4}=(\nu L^3)^{1/8}\le C_0^{1/8}.
\]
In IV use $\sqrt{\nu Lp_n}\ge\sqrt\nu L$ for $n\ne0$ and~\eqref{engax:IV} for $n=0$.

For III put $K=(1+n^2+L^2R^2)^{1/2}$ and $b_c=R(t_0/R^4)^{1/3}$. The two coefficients in the displacement estimate of Proposition~\ref{rw09:coupled} or~\ref{rw14:IIImer} are, up to constant factors,
\[
 R^{-s}\sqrt{\nu LK}\quad\text{on }\|\nabla_l\Phi_1\|_2,
 \qquad R^{-s}Lb_cK\quad\text{on }\|\Phi_2\|_2 .
\]
Indeed, in~\eqref{engax:IIIregional} one has
$\|\Phi_2\|_*=R^3\|\phi_2\|_0$ and $b_c=R\epsilon$.
Since $K\ge LR$, $R^{-s}\sqrt{\nu LK}\ge\sqrt\nu L$ at $s=1/2$.
On the support of $\Phi_2$ we have $r\asymp R$, and hence
\[
 \|\Phi_2\|_Z\lesssim R^{-s}K\|\Phi_2\|_2,\qquad
 \frac{\sqrt\nu L}{Lb_c}=\mu^{1/6}R^{1/3}\lesssim1 .
\]
In V use $q=p_n+d^{-1}$ and $\delta=t_0^{1/3}$. The coefficient of $\|\nabla_l\Phi_1\|_2$ is at least $\sqrt\nu L$ both in $\PoloidalGraph$ and in~\eqref{engax:V}. For the other part,
\[
 \|\Phi_2\|_Z\lesssim q\|\Phi_2\|_s,\qquad
 \frac{\sqrt\nu Lq}{L\delta q}=\mu^{1/6}\lesssim1 .
\]
Taking the infimum over the admissible decompositions proves $\sqrt\nu L\|\Phi\|_Z\lesssim\|F\|_{\ForcingSpace}$ in both regions.

By Lemma~\ref{der:frozen-wall-trace}, we also have the boundary term in \eqref{seriesI:graph}.

\Needspace{22\baselineskip}
\emph{Step 5. Existence and passage to the limit.}
For fixed $l\ne0$ let $\mathcal V_l=\{v\in H^1_0(D)^3:\operatorname{div}_l v=0\}$. On this space the weak form is
\[
 \nu(\nabla_l V,\nabla_l\varphi)
 +\big(il(\lambda-r^2)V-2(\PlanePoint\cdot V_h)e_3,\varphi\big)
 =(F,\varphi) .
\]
The first form is coercive. The second defines a compact operator from $\mathcal V_l$ into $\mathcal V_l'$ by the compact embedding $\mathcal V_l\hookrightarrow L^2(D)^3$. A weak kernel vector is smooth by the Stokes estimate of Lemma~\ref{rw23:high}. The bound~\eqref{seriesI:graph} with $F=0$ gives $\nabla_lV=0$, hence $V=0$. The Fredholm alternative now gives existence.

To treat the axial force at the axis, use $r^{-1/2}\in L^3(D)$ and $H^1(D)\hookrightarrow L^6(D)$. We obtain
\begin{align*}
 |(F_3,\varphi_3)|
 &\le \|r^{1/2}F_3\|_2\|r^{-1/2}\|_3\|\varphi_3\|_6\\
 &\lesssim L^{-1}\|F\|_{\ForcingSpace}\|\varphi\|_{H^1(D)} .
\end{align*}
Since $\|F_h\|_2\le\|F\|_{\ForcingSpace}$, the entire force belongs to $\mathcal V_l'$.
Choose smooth $F_j$ converging to $F$ in $\ForcingSpace$ by truncating away from the axis and mollifying. The corresponding $V_j$ converge in $\mathcal V_l$, and~\eqref{seriesI:graph} applied to $V_j-V_k$ gives convergence in each of the displayed norms, including the wall traces. Orthogonality of the angular modes in the squared component norms allows us to sum the estimates. The weak form of~\eqref{seriesI:pressure} then recovers the pressure without requiring a trace of $F$.
\end{proof}

\proofpart{Linear evolution in moving coordinates}{part:linear}{%
The resolvent bounds apply to a fixed operator and a single mode. We pass to the initial-value problem, allow the coefficients to vary with time, and sum over the nonzero axial modes.}

\section{The forced evolution problem}\label{seriesII:intro}

For the nonlinear problem we need bounds uniform in the viscosity and the length of the time interval. The principal coefficients of the viscosity and pressure now depend on a map of the disk. We estimate the response to a prescribed force before projecting it onto divergence-free fields.

The stationary analysis of Part~I gives the resolvent estimates at low axial frequencies with the no-slip boundary condition, with constants uniform in the spectral region. Three estimates are needed to pass from the resolvent to the evolution:
\begin{enumerate}[label=(\arabic*),leftmargin=2em,itemsep=2pt]
\item the response to a force with zero initial data, which follows from the resolvent bounds by causal Laplace inversion;
\item the estimate for nonzero initial data, for which the initial velocity must be lifted to a trajectory with the correct wall trace and with a bound in the weighted dissipation norm;
\item the bound for the supremum in time in the velocity norm.
\end{enumerate}
These three estimates play different roles in the nonautonomous argument.

\subsection{Setting and coefficient assumptions}

We write $D=\{\PlanePoint\in\mathbb R^2:|\PlanePoint|<1\}$, $r=|\PlanePoint|$ and
$\mathcal O=D\times\mathbb T_{L_z}$, where
$\mathbb T_{L_z}=\mathbb R/(L_z\mathbb Z)$ and $L_z=2\pi/\ell_0$ with
$\ell_0>0$ fixed. The base profile is $W(\PlanePoint)=1-r^2$. All derivatives
of vector fields are taken in Cartesian components, with
$D_{\PlanePoint}=(\partial_{\PlanePoint_1},\partial_{\PlanePoint_2})$, $\nabla=(D_{\PlanePoint},\partial_z)$ and
$\Omega=\PlanePoint^\perp\cdot D_{\PlanePoint}=\partial_\theta$. The variable $\tau$
denotes the time in the moving coordinates. We set $s=1/2$ and $w=r^{-1/2}$.

Let $\CoordinateMap(\tau,\PlanePoint)=\PlanePoint-\eta(\tau,\PlanePoint)$ be an orientation-preserving diffeomorphism of $D$ that fixes $\partial D$. We write $(D_{\PlanePoint}\CoordinateMap)_{ij}=\partial_{\PlanePoint_j}\CoordinateMap_i$, let $a=a(\tau)>0$, and set
\[
 A=(D_{\PlanePoint}\CoordinateMap)^{-1},\qquad
 G=AA^{\mathsf T},\qquad
 J=\det A,\qquad
 \mathsf H=(aJ)^{-1}\operatorname{diag}(G,1).
\]
The coefficient fields are independent of the axial variable. At
$\tau=0$, we require $\CoordinateMap(0,\PlanePoint)=\PlanePoint$ and $a(0)=1$. On $[0,T]$, we measure their
size by
\begin{equation}\label{seriesII:coef-size}
 \begin{split}
 e_T={}&
 \mathop{\mathrm{ess\,sup}}_{0\le\tau\le T}
 \big(\|\eta\|_2+\|(1,w\Omega)D_{\PlanePoint}^3\eta\|_2+|a-1|\big)\\
 &+\nu^{-1}\mathop{\mathrm{ess\,sup}}_{0\le\tau\le T}
 \big(\|(1,w\Omega)D_{\PlanePoint}\eta_\tau\|_2+|a_\tau|\big).
 \end{split}
\end{equation}
Here the spatial norms of the coefficients are taken on $D$. It suffices to
assume that $\eta$ and $a$ are absolutely continuous in time with values in the spaces of
their displayed first time derivatives. The estimates below start
from smooth coefficients and use \eqref{seriesII:coef-size} to
control their limits. The bound on the time derivative gives
an increment of order $e_T\nu|\tau-\sigma|$ in the weighted coefficient
norm. For example, we have
\begin{align*}
 \|(1,w\Omega)D_{\PlanePoint}(\eta(\tau)-\eta(\sigma))\|_2
 &\le\Big|\int_\sigma^\tau\|(1,w\Omega)D_{\PlanePoint}\eta_\tau(\tau')\|_2\,d\tau'\Big|
 \le e_T\nu|\tau-\sigma|,\\
 |a(\tau)-a(\sigma)|&\le e_T\nu|\tau-\sigma| .
\end{align*}
In the estimates below, \(e\) denotes an upper bound for \(e_T\).

\subsection{Velocity and forcing spaces}

The following spaces are taken on the subspace $P_0 f=0$. This restriction matters since a purely axial, $z$-independent field is invisible to both expressions. For $f=(f_h,f_3)$ we define
\begin{align*}
 \|f\|_{\ForcingSpace}
 &=\big\|(w(1,\Omega,r\partial_z)f_h,\,
              rw\partial_z f_3)\big\|_2,\\
 \|f\|_{\VelocitySpace}
 &=\big\|((w/r)(\Omega^2,r\partial_z,r^2\partial_z^2)f_h,\,
              w(1,\Omega,r\partial_z)\partial_z f_3)\big\|_2 .
\end{align*}
The $L^2$ norm of a tuple is the square root of the sum of the squares of the
norms of its components. In $\VelocitySpace_l$ and $\ForcingSpace_l$, the axial derivatives are replaced by $il$ on a
single mode. For tensors such as $\nabla f$, the distinction between
horizontal and axial components refers to the velocity index.

When $f$ has just one axial frequency, we use the normalization $f=L_z^{-1/2}f_l e^{ilz}$. The single-mode convention of Section~\ref{seriesI:intro} adds the transverse and axial norms. For either space the two conventions are equivalent, since
\[
 (A^2+B^2)^{1/2}\le A+B\le\sqrt{2}\,(A^2+B^2)^{1/2}\qquad(A,B\ge0).
\]
For a time weight $b>0$, we write
\[
 E_3[V;T]=\|e^{b\tau}V\|_{L^\infty(0,T;\VelocitySpace)}
       +\sqrt\nu\|e^{2b\tau}\nabla V\|_{L^2(0,T;\VelocitySpace)},\qquad
 \|F\|_{\mathcal Y_b(0,T)}=\|e^{2b\tau}F\|_{L^2(0,T;\ForcingSpace)}.
\]
These are the velocity and force norms used in Part~III. For the coefficients produced by the modulation
equations of Part~III, the displacement energy controls the first line of
\eqref{seriesII:coef-size} and the bound on $D_{\PlanePoint}\eta_\tau$ in its second
line, and the amplitude equation gives
$|a_\tau|\lesssim\nu(\|D_{\PlanePoint}\eta\|_\infty+|a-1|)$.

\Needspace{18\baselineskip}
\begin{proposition}[Forced evolution in moving coordinates]\label{seriesII:main}
There exist $\nu_0,e_*,\epsilon,C>0$,
 depending only on $\ell_0$, with the following property. Let
$0<\nu\le\nu_0$, $b=\epsilon\sqrt\nu$ and $e_T\le e_*$ in
\eqref{seriesII:coef-size}. Suppose that $V_{\rm in}\in H^2(\mathcal O)^3$
is solenoidal, has zero trace at the pipe wall and has zero axial mean,
and let $F$ have zero axial mean and finite $\mathcal Y_b(0,T)$ norm.
Then there is a unique velocity solving
\[
 \begin{aligned}
 \partial_\tau V+W\partial_z V-2(\PlanePoint\cdot V_h)e_3
 -\frac{\nu}{a}(G:D_{\PlanePoint}^2+\partial_z^2)V+\mathsf H\nabla p&=F,\\
 \operatorname{div}V=0,\qquad
 V|_{\partial D\times\mathbb T_{L_z}}=0,\qquad
 V|_{\tau=0}&=V_{\rm in}
 \end{aligned}
\]
in the distributional sense, in the class
\[
 V\in C([0,T];L^2(\mathcal O))\cap L^2(0,T;H^1_0(\mathcal O)),\qquad
 p\in L^2(0,T;L^2(\mathcal O)).
\]
The pressure is unique up to an additive function of time.
The velocity has zero axial mean and satisfies
\begin{equation}\label{evol:estimate}
 E_3[V;T]\le
 C\left(\|V_{\rm in}\|_{H^2(\mathcal O)}
       +\nu^{-1/2}\|F\|_{\mathcal Y_b(0,T)}\right).
\end{equation}
The estimate and the construction are uniform in $T$. For smooth forces no condition is imposed on the divergence or on the normal trace. For general data, the axial component need only satisfy
$r^{1/2}\partial_zF_3\in L^2$ on the finite interval. In particular,
$F_3$ need not be square integrable without the weight.
\end{proposition}

\subsection{Proof structure}

\paragraph{Low axial frequencies.} For $\nu l^2\le2$, we first consider the flat evolution, that is, the evolution with $\CoordinateMap=\PlanePoint$ and $a=1$. The regional
resolvent estimates and the causal contour argument give the
response with zero initial data on the line
\[
 z=-\gamma+i\xi=il(\lambda-1),\qquad
 0\le\gamma\lesssim\sqrt{\nu|l|} .
\]
The initial lift has its own
estimate for the wall trace. The axisymmetric meridional and swirl responses
and the nonaxisymmetric evolution then give the flat space-time and
supremum-in-time bounds in the same velocity space.

\paragraph{Frozen coefficients.} The pressure projection for $\mathsf H$ has the common solenoidal
range. The frozen resolvents at low frequencies and their time increments
are controlled in a common graph, and the
difference of the operators at the times $\tau$ and $\sigma$ is bounded by
\[
 Ce_T\big((\sqrt\nu|\tau-\sigma|)^{3/4}+\sqrt\nu|\tau-\sigma|\big) .
\]
On intervals of length $\nu^{-1/2}$, the frozen
responses continue causally to all later intervals. The exponentially
summable tails of these responses give a contraction for the error
made by replacing the actual operator by the frozen ones
(Section~\ref{eng:evolution}). The flat homogeneous solution gives
the nonzero initial trace, and the flat bound for the supremum in time is used
again with the resulting inhomogeneity.

\paragraph{High axial frequencies.} If $\nu l^2\ge2$, the axial diffusion gives the required estimate by a
weighted energy argument (Proposition~\ref{rw16:main}). Combining the
two frequency ranges by Parseval's identity, we obtain \eqref{evol:estimate}.

\paragraph{Organization of Part~II.} Section~\ref{engt:section} constructs the causal wall trace for the initial-value problem. Section~\ref{engax:time-section} treats the flat axisymmetric evolution, and Section~\ref{engb:bridge} derives the flat evolution at low axial frequencies and nonzero angular orders from the resolvent estimates of Part~I. Section~\ref{evol:pressure} controls the pressure, the angular summation and the variation of the frozen operator. Section~\ref{enghw:section} proves the weighted estimate at high axial frequencies, and Section~\ref{eng:evolution} assembles the nonautonomous evolution and proves Proposition~\ref{seriesII:main}. Appendix~\ref{engaux:sec} collects the analytic estimates on the fixed pipe.

\section[The initial wall trace]{A causal wall trace for the initial-value problem}\label{engt:section}

In this section, we solve the initial-value problem for the poloidal vorticity with the no-slip condition. For a potential with zero Dirichlet value at the wall, the remaining no-slip condition on the initial data is the scalar
moment condition $(T_D^{-1}w_0)'(1)=0$. By this condition, the wall slope of the Dirichlet comparison solution vanishes at time zero, and we use this vanishing trace when we truncate the slope to positive times at the Sobolev order $3/4$.

We fix $1/2\le s<1$, $N=|n|\ge1$, $L=|l|\ge\ell_0>0$,
$0<\nu\le\nu_0(\ell_0,s)$ and $\nu L^2\le2$, and set
\begin{gather*}
 \kappa=(N^2+L^2r^2)^{1/2},\qquad k=\kappa/r,\qquad p=\kappa(1),\\
 a=p^2r/\kappa^2,\qquad T=a^{-1}(a\partial_r)'-k^2,\qquad D_k=(\partial_r,k).
\end{gather*}
We write $\|u\|_s^2=\int_0^1|u|^2r^{1-2s}dr$ and
$\WeightedGradient(v)=\|\sqrt\kappa D_k v\|_s$. Each elliptic inverse is the solution that is regular at the axis, and $T_D^{-1}$ has zero potential at the wall. We define
\[
 M(w,v)=(\nu L)^{1/4}\|w\|_s+\sqrt\nu\|kw\|_s
       +\nu^{5/6}L^{2/3}\|w'\|_s+\sqrt L \WeightedGradient(v).
\]

\begin{proposition}[Causal initial-value estimate]\label{rw17:initial}

Let $w_0\in L_s^2$ satisfy $(T_D^{-1}w_0)'(1)=0$. For
$0\le\gamma\le c_s\sqrt{\nu L}$, the causal solution of
\[
 (\partial_t+il(1-r^2)-\nu T)w= f_1'+f_2,\qquad
 v=T_D^{-1}w,\quad v'(t,1)=0,\quad w(0)=w_0
\]
satisfies
\begin{equation}\label{engt:initial}
 \|M(e^{\gamma t}w,e^{\gamma t}v)\|_{L^2(0,\infty)}
 \le C_{s,\ell_0}\left(\|w_0\|_s+
 \nu^{-1/2}\|e^{\gamma t}(f_1,f_2/k)\|_{L^2_tL_s^2}\right).
\end{equation}
For each fixed mode and viscosity, $w(t)\to w_0$ strongly in
$L_s^2$ as $t\downarrow0$.
The constant $C_{s,\ell_0}$ is independent of $n$, $l$ and $\nu$.
\end{proposition}
Let $w_D$ solve the comparison problem with $w_D(t,1)=0$ and with
the prescribed initial data and force. Its potential
$v_D=T_D^{-1}w_D$ satisfies $v_D(t,1)=0$, but its slope may be nonzero.
The wall condition determines the correction in frequency.
Let $U_b$ solve the homogeneous vorticity equation with $U_b(1)=1$,
and let $V_b=T_D^{-1}U_b$. We write $\widehat w_{D,\gamma}$ for the
Fourier transform in time of $e^{\gamma t}w_D$ and $m=e^{\gamma t}v_D'(t,1)$.
Since $(T_D^{-1}\widehat w_{D,\gamma})'(1)=\widehat m$ and $(T_D^{-1}U_b)'(1)=V_b'(1)$, we have
\[
  \left(T_D^{-1}\left[\widehat w_{D,\gamma}-
           \frac{U_b}{V_b'(1)}\widehat m\right]\right)'(1)
   =\widehat m-\frac{V_b'(1)}{V_b'(1)}\widehat m=0 .
\]
Here the unit wall value belongs to the vorticity $U_b$, and the slope belongs
to its potential $V_b$. For the initial-value problem, the extension of $w_D$ to $t<0$ is an auxiliary solution. We cancel the slope only on $t>0$. With $m_+=\mathbf1_{t>0}m$, the corrected slope on the full line is
\[
 \mathcal F^{-1}\!\left[
 \left(T_D^{-1}\left[\widehat w_{D,\gamma}
        -\frac{U_b}{V_b'(1)}\widehat m_+\right]\right)'(1)
 \right]=m-m_+=\mathbf1_{t<0}m .
\] Below, we prove the norm bound for
this truncation and the vanishing of the resulting correction at the initial time.

We use the scalar Dirichlet bounds and the normalized wall layer of
 Part~I, which give \eqref{engt:weak} for the
 comparison vorticity and \eqref{engt:unit} for the graph of a unit slope.
On the line \(z=-\gamma+i\omega\) we retain the notation
\begin{align*}
 Q&=z+il(1-r^2),\qquad \delta=(\nu/L)^{1/3},\qquad
 A=p+\delta^{-1}+\sqrt{|\omega|/\nu},\\
 B&=\sqrt L+\big[(\nu L)^{1/4}+\sqrt\nu p\big]A^{1/2}
                 +\nu^{5/6}L^{2/3}A^{3/2}.
\end{align*}
We take \(2c_s\) within the strips of Lemma~\ref{rw17:dirichlet}
and Proposition~\ref{rw11:laplace}.

\subsection{The positive-time extension}

\begin{lemma}[Matching the initial value across time zero]\label{rw17:match}
Under the assumptions of Proposition~\ref{rw17:initial}, there exists a
comparison solution $w_D$ on the whole time line whose restriction to $t>0$ solves
the Dirichlet problem with the initial value $w_0$ and the force $f_1'+f_2$. Set
$m(t)=e^{\gamma t}(T_D^{-1}w_D(t))'(1)$. Then $m(0)=0$, and

\[
 \|B\widehat m\|_2+\|M(e^{\gamma t}w_D,e^{\gamma t}T_D^{-1}w_D)\|_{L^2_t}
 \lesssim\|w_0\|_s+\nu^{-1/2}\|e^{\gamma t}(f_1,f_2/k)\|_{L^2_tL_s^2}.
\]

\end{lemma}
\begin{proof}
\emph{Step 1. The homogeneous problem.} We evolve $w_0$ on $t>0$
with the boundary condition $w_D(t,1)=0$. On $t<0$, we solve
$(\partial_t+il(1-r^2)+\nu T)w_D=0$ with $w_D(t,1)=0$ and the same value at $t=0$.
Let $u(\tau)=w_D(-\tau)$ for $\tau>0$. Then $\partial_\tau u(\tau)=-(\partial_tw_D)(-\tau)=(il(1-r^2)+\nu T)u(\tau)$, and by the real-part estimate of
Lemma~\ref{rw17:dirichlet} and $e^{2\gamma t}\le1$ for $t<0$, we have
\begin{align*}
 (\partial_\tau-il(1-r^2)-\nu T)u&=0,\qquad u(0)=w_0,\\
 \tfrac12\partial_\tau\|u\|_s^2+c_s\nu\|D_k u\|_s^2&\le0,\qquad
 \nu\int_{-\infty}^0e^{2\gamma t}\|D_k w_D(t)\|_s^2dt
 \lesssim_s\|w_0\|_s^2 .
\end{align*}
This estimate extends from smooth Dirichlet data by the density of such data in $L_s^2$.
On $t<0$, we have $(\partial_t+il(1-r^2)-\nu T)w_D=-2\nu Tw_D$. Since $T=\partial_r^2+(a'/a)\partial_r-k^2$, this source has the divergence form
\begin{align*}
 -2\nu T w_D&=g_1'+g_2,\qquad
 g_1=-2\nu w_D',\qquad
 g_2=-2\nu\{(a'/a)w_D'-k^2w_D\},\\
 \nu^{-1/2}\|e^{\gamma t}(g_1,g_2/k)\|_{L_t^2(t<0;L_s^2)}
 &\lesssim\sqrt\nu\,\|e^{\gamma t}D_k w_D\|_{L_t^2(t<0;L_s^2)}
 \lesssim_s\|w_0\|_s ,
\end{align*}
where we used $|a'/a|=|1-2L^2r^2/\kappa^2|/r\le r^{-1}\le k$, which follows from $0\le L^2r^2/\kappa^2\le1$ and $\kappa\ge N\ge1$.

\emph{Step 2. The forced problem.} For the forced problem with zero initial value, we extend the force
by zero to negative times and take the causal Dirichlet solution $u_F$.
Testing the equation against $u_F$ in $L_s^2$ and integrating the
derivative of the force by parts gives
\begin{align*}
 \tfrac12\partial_t\|u_F\|_s^2+c_s\nu\|D_k u_F\|_s^2
 &\le C_s\|(f_1,f_2/k)\|_s\|D_k u_F\|_s,\\
 \sup_{0\le\tau\le t}\|u_F(\tau)\|_s^2
 &\lesssim_s \nu^{-1}\int_0^t\|(f_1,f_2/k)\|_s^2\,d\tau .
\end{align*}
Here $1/r\le k$. Applying the same bound to differences of smooth
approximations gives continuity in $L_s^2$ and $u_F(0)=0$.
Let $w_D$ be the sum of
the two solutions. For its two one-sided branches $w_\pm$, we have
\[
 \partial_t w_D
 ={\bf1}_{t>0}\partial_t w_++{\bf1}_{t<0}\partial_t w_-
   +(w_+(0)-w_-(0))\delta_0,
 \qquad w_+(0)=w_-(0)=w_0 .
\]
In particular, no interface term appears.

\emph{Step 3. The weighted Fourier transform.} For fixed parameters set $c=r^{-s}\kappa/p$ and let $\mathcal V_s$ be the completion of $C_c^\infty(0,1)$ in the norm $\|D_k u\|_s$. Since $ac^2=r^{1-2s}$, the Dirichlet form of $-T$ is
\begin{align*}
 \mathfrak t_s(u,v)
 &=\int_0^1\left(u'\bar v'+k^2u\bar v+2(c'/c)u'\bar v\right)r^{1-2s}\,dr,\\
 |\mathfrak t_s(u,v)|&\le (1+2s)\|D_k u\|_s\|D_k v\|_s,\qquad
 \Re\mathfrak t_s(u,u)\ge(1-s)\|D_k u\|_s^2 .
\end{align*}
Indeed $|c'/c|\le sk$ and $2|u'|k|u|\le|D_k u|^2$. This closed sectorial form defines the Dirichlet realization on $L_s^2$. Its form domain embeds compactly in the weighted space, since $k\ge1/r$ bounds the mass on a shrinking disk about the axis, and Rellich's theorem applies on each complementary annulus. The bounded imaginary potential preserves the sectoriality.
Decrease $c_s$ so that \eqref{engt:weak} holds for all shifts in $[0,2c_s\sqrt{\nu L}]$. If $z$ is an eigenvalue of the generator $\nu T-il(1-r^2)$, then the real part gives $\Re z<0$, and \eqref{engt:weak} excludes $-2c_s\sqrt{\nu L}\le\Re z\le0$. Spectral mapping for the compact analytic semigroup gives exponential decay faster than $e^{-\gamma t}$ at fixed parameters. We first take smooth data with the force compactly supported in time. The weighted Fourier transform is then legitimate, and Step~4 gives the uniform estimate needed for approximation.

\emph{Step 4. The negative endpoint.} Let $\chi_R(t)=0$ for $t\le-2R$ and
$\chi_R(t)=1$ for $t\ge-R$, with $|\chi_R'|\le2/R$.
The function $\chi_Rw_D$ has the additional
source $\chi_R'w_D$. By $e^{\gamma t}\le1$ on the support of $\chi_R'$, $\sup_{t<0}\|w_D(t)\|_s\le\|w_0\|_s$ and $k\ge L$, we have
\begin{align*}
 \|e^{\gamma t}\chi_R' w_D/k\|_{L_t^2L_s^2}
 &\le\frac{2}{LR}\|w_D\|_{L^2(-2R,-R;L_s^2)}
 \le\frac{2R^{1/2}}{LR}\sup_{t<0}\|w_D(t)\|_s
 \lesssim \frac{\|w_0\|_s}{L\sqrt R},\\
 \|(1-\chi_R)e^{\gamma t}(g_1,g_2/k)\|_{L_t^2L_s^2}
 &\longrightarrow0 ,
\end{align*}
where the second limit follows from the square integrability in Step~1.
For fixed $l$ and $\nu$, the first error also tends to zero as $R\to\infty$.
Applying Plancherel's theorem to \eqref{engt:graph} and using the bound for $(g_1,g_2/k)$ on the negative half-line, we obtain the estimate of the lemma. For fixed parameters, the moment
is bounded on $L_s^2$ by its integral kernel in
Lemma~\ref{rw17:moment}. More precisely, with $\mathcal M(w)=(T_D^{-1}w)'(1)$, $Th=0$, $h(1)=1$ and $K_*=r^sp^2/\kappa^2$,
\[
 |\mathcal M(w)|\le\|K_*h\|_{L^2(r\,dr)}\|w\|_s .
\]
Thus the above estimate passes to arbitrary initial data in $L_s^2$ and weighted $L_t^2$ forces by approximation. No compatibility is required in the approximation of the comparison problem. The local energy estimates give convergence in $C([-T,T];L_s^2)$ on every compact interval. Since $B(\omega)\gtrsim_{\nu,l,n}1+|\omega|^{3/4}$, the resulting $H^{3/4}$ trace agrees with $e^{\gamma t}\mathcal M(w_D(t))$ at every time. In particular, $m(0)=\mathcal M(w_0)=0$.
\end{proof}

\begin{lemma}[Extension of a vanishing time trace]\label{rw17:extension}
If $B\widehat m\in L^2(\mathbb R)$ and $m(0)=0$, then
$m_+={\bf1}_{(0,\infty)}m$ satisfies
\[
             \|B\widehat m_+\|_2\le C\|B\widehat m\|_2 .
\]
The constant is independent of the coefficients of $B$.
\end{lemma}
\begin{proof}
Let $P=p+\delta^{-1}$, $C_1=(\nu L)^{1/4}+\sqrt\nu p$ and
$C_3=\nu^{5/6}L^{2/3}$. In the notation of Part~I, we have $B=\sqrt L+C_1A^{1/2}+C_3A^{3/2}$ with $A=P+\nu^{-1/2}|\omega|^{1/2}$. Since $(x+y)^\theta\asymp_\theta x^\theta+y^\theta$ for $x,y\ge0$ and $\theta>0$, we get
\begin{align*}
 B(\omega)&\asymp b_0+b_1|\omega|^{1/4}+b_3|\omega|^{3/4},\\
 b_0&=\sqrt L+C_1P^{1/2}+C_3P^{3/2},\qquad
 b_1=C_1\nu^{-1/4},\quad b_3=C_3\nu^{-3/4}.
\end{align*}
For $a\in\{1/4,3/4\}$, the Gagliardo seminorm of $m_+$ satisfies
\begin{align*}
 [m_+]_{\dot H^a(\mathbb R)}^2
 &=[m]_{\dot H^a(0,\infty)}^2
 +2\int_0^\infty |m(t)|^2\int_{-\infty}^0(t-\sigma)^{-1-2a}
                  d\sigma\,dt\\
 &=[m]_{\dot H^a(0,\infty)}^2+a^{-1}\int_0^\infty t^{-2a}|m(t)|^2dt .
\end{align*}
It suffices to bound the last integral by $C[m]_{\dot H^a(\mathbb R)}^2$. Let $I_j=(2^j,2^{j+1})$, $j\in\mathbb Z$, and
let $m_j$ be the average of $m$ over $I_j$. By Jensen's inequality, we have
\begin{align*}
 \|m-m_j\|_{L^2(I_j)}^2
 &\le |I_j|^{-1}\int_{I_j^2}|m(t)-m(v)|^2\,dt\,dv,\\
 |m_{j+1}-m_j|^2
 &\le(|I_j||I_{j+1}|)^{-1}
   \int_{I_j\times I_{j+1}}|m(t)-m(v)|^2\,dt\,dv .
\end{align*}
Since $|t-v|\le3\cdot2^j$ on both domains of integration and $|I_j|=2^j$, we get
\[
 \sum_j2^{-2aj}\|m-m_j\|_{L^2(I_j)}^2
 +\sum_j2^{(1-2a)j}|m_{j+1}-m_j|^2
 \lesssim_a [m]_{\dot H^a(\mathbb R)}^2 .
\]
If $a<1/2$, then $|m_j|^2\le2^{-j}\|m\|_{L^2}^2$ gives $m_j\to0$ as $j\to+\infty$.
If $a>1/2$, then $m$ is continuous, and $m_j\to m(0)=0$ as $j\to-\infty$. Let $d_j=m_{j+1}-m_j$,
$e=1/2-a$ and $D_j=2^{ej}|d_j|$. Then $m_j=-\sum_{k\ge0}d_{j+k}$ for $e>0$ and $m_j=\sum_{k\ge1}d_{j-k}$ for $e<0$, which give
\[
 2^{ej}|m_j|\le
 \begin{cases}
 \sum_{k\ge0}2^{-ek}D_{j+k}, &e>0,\\
 \sum_{k\ge1}2^{ek}D_{j-k}, &e<0 .
 \end{cases}
\]
Since $t^{-2a}\le2^{-2aj}$ on $I_j$, we have $\int_{I_j}t^{-2a}|m|^2\,dt\le2\cdot2^{-2aj}\big(\|m-m_j\|_{L^2(I_j)}^2+2^j|m_j|^2\big)$. By Young's inequality for the discrete convolutions, we obtain
\[
 \int_0^\infty t^{-2a}|m(t)|^2dt
 \lesssim_a\sum_j2^{-2aj}\|m-m_j\|_{L^2(I_j)}^2
            +\sum_j2^{2ej}|m_j|^2
 \lesssim_a [m]_{\dot H^a}^2 .
\]
Combining the bounds for $a=1/4$ and $a=3/4$ with the coefficients $b_1$ and $b_3$ and using
$\|m_+\|_2\le\|m\|_2$ for $b_0$, we complete the proof.
\end{proof}

\begin{lemma}[Causal response to a prescribed slope]\label{rw17:causal}
Let $S_\omega=U_b(\omega)/V_b'(1;\omega)$. If $\operatorname{supp} h
\subset[0,\infty)$ and $B\widehat h\in L^2$, then the inverse Fourier
transform of $S_\omega\widehat h$ is supported on $[0,\infty)$, and its
graph norm on the weighted line is at most $C\|B\widehat h\|_2$.
\end{lemma}
\begin{proof}
The graph bound follows from Lemma~\ref{rw17:layer}. To prove the support property, let
$S(z)=U_b(z)/V_b'(1;z)$. The Dirichlet solution is analytic for
$\Re z>-\gamma$. By \eqref{engwo:mass}, its wall slope is bounded away
from zero on each compact subset up to the boundary line, so that
$S$ has no pole there. By \eqref{engwo:mom}--\eqref{engwo:inner},
we have $\|S(z)\|_s\le C(1+|z|)^d$ for fixed $n,l,\nu$ and some finite $d$.

Suppose first that $h$, the input on the weighted time line, is smooth and supported in
$[a_0,b_0]\subset(0,\infty)$. Let $h_{\rm phys}(t)=e^{-\gamma t}h(t)$ and
\[
 H(z)=\int_{a_0}^{b_0}e^{-zt}h_{\rm phys}(t)\,dt,\qquad
 H(-\gamma+i\omega)=\widehat h(\omega).
\]
Integrating by parts $m>d+2$ times, we get
\[
 H(z)=z^{-m}\int_{a_0}^{b_0}e^{-zt}h_{\rm phys}^{(m)}(t)\,dt,\qquad
 |z|^m|H(z)|\le e^{-a_0 \sigma}\|h_{\rm phys}^{(m)}\|_1\quad(\sigma=\Re z\ge0).
\]
For any fixed $\sigma\ge1$, the same calculation gives $|H(z)|\lesssim_\sigma|\Im z|^{-m}$
in the strip $-\gamma\le\Re z\le \sigma$. On the two horizontal
sides at heights $\pm R$, whose length is $\sigma+\gamma$, the integrand is therefore $O_{\sigma}(R^{d-m})$. By Cauchy's theorem, we obtain
\begin{align*}
 e^{-\gamma t}\mathcal F^{-1}(S_\omega\widehat h)(t)
 &=\frac{1}{2\pi}\int_{\mathbb R}e^{(\sigma+iy)t}S(\sigma+iy)H(\sigma+iy)\,dy,\\
 \big\|e^{-\gamma t}\mathcal F^{-1}(S_\omega\widehat h)(t)\big\|_s
 &\lesssim_h e^{(t-a_0)\sigma}\int_{\mathbb R}(\sigma^2+y^2)^{(d-m)/2}\,dy
 \lesssim_h e^{(t-a_0)\sigma}\sigma^{1+d-m}.
\end{align*}
For fixed $t<a_0$, the right-hand side tends to zero as $\sigma\to\infty$.
For a general $h$ with the stated support, we translate $h$ by a positive
distance into the half-line and then mollify and truncate. These smooth
inputs converge in $H^{3/4}$, and therefore in the norm
$\|B\widehat h\|_2$ for fixed parameters, and the graph bound passes
the vanishing on $t<0$ to the limit.
\end{proof}

\begin{lemma}[Strong trace of the wall correction]\label{rw17:strongtrace}
For fixed $(\nu,l,n,s)$, the map $h\mapsto\mathcal F^{-1}(S_\omega
\widehat h)$ is continuous from $\{h:B\widehat h\in L^2\}$ to
$C_b(\mathbb R;L_s^2)$. For $h$ supported in $[0,\infty)$, its value at zero vanishes.
\end{lemma}
\begin{proof}
\emph{Step 1. The overlap of the wall layers.}
For $A_i=A(\omega_i)$ with $A_1\le A_2$, we prove that
\begin{equation}\label{engt:overlap}
       |(S_{\omega_1},S_{\omega_2})_s|\lesssim A_1 .
\end{equation}
On $r>1/2$, by the one-dimensional
$H^1$ interpolation inequality and the bounds for the mass and the derivative, we have $\|U_{b,1}\|_\infty\lesssim1$.
Splitting this wall annulus into intervals of length $A_2^{-1}$ and using
\eqref{engt:cwz} on each of them, we get $\|U_{b,2}\|_{L^1(1/2,1)}\lesssim A_2^{-1}$.
On $r<1/2$, the weighted masses are exponentially small.
Dividing by the two slopes, we obtain \eqref{engt:overlap}.

\emph{Step 2. Summation over the frequencies.} For fixed
parameters, $A(\omega)\asymp_\nu 2^{j/2}$ on $|\omega|\asymp2^j$
if $j$ exceeds a fixed threshold. Let
$a_j=2^{3j/4}\|\widehat h\|_{L^2(|\omega|\asymp2^j)}$.
By the Cauchy--Schwarz inequality on a pair of annuli and \eqref{engt:overlap}, we have
\[
 \sup_t\left|\left\langle
     \mathcal F^{-1}_j(S\widehat h)(t),
     \mathcal F^{-1}_k(S\widehat h)(t)
                         \right\rangle_s\right|
 \le C_{n,l,\nu}\,2^{-|j-k|/4}a_ja_k .
\]
Here $\mathcal F^{-1}_j$ restricts the integral to the $j$th annulus. Indeed, for
$B_j=\{2^j\le |\omega|<2^{j+1}\}$ and $j\le k$ above the fixed threshold, we have
\begin{align*}
 A_j\|\widehat h\|_{L^1(B_j)}\|\widehat h\|_{L^1(B_k)}
 &\lesssim_{n,l,\nu} 2^{j/2}2^{j/2+k/2}2^{-3(j+k)/4}a_ja_k
 =2^{-(k-j)/4}a_ja_k,\\
 \sup_t\Big\|\sum_{j\ge J}\mathcal F_j^{-1}(S\widehat h)(t)\Big\|_s^2
 &\lesssim_{n,l,\nu}\sum_{j,k\ge J}2^{-|j-k|/4}a_ja_k
 \lesssim_{n,l,\nu}\sum_{j\ge J}a_j^2\longrightarrow0 ,
\end{align*}
where $A_j=\sup_{B_j}A$, and $(a_j)\in\ell^2$ by the term of order $3/4$ in
$B$. The remaining bounded frequencies give continuous inverse transforms.
For data supported in $[0,\infty)$, by Lemma~\ref{rw17:causal}, the
continuous representative vanishes on $t<0$, and therefore at $t=0$.
\end{proof}

\begin{proof}[Proof of Proposition~\ref{rw17:initial}]
Let $w_D$ be the Dirichlet comparison solution of Lemma~\ref{rw17:match},
and let the correction on the weighted line be
\[
 b(t)=\mathcal F^{-1}(S_\omega\widehat m_+)(t),\qquad
 S_\omega=U_b(\omega)/V_b'(1;\omega).
\]
Since $U_b(\omega)$ solves the homogeneous vorticity equation at each frequency, $e^{-\gamma t}b$ solves the homogeneous equation, and
\[
 (T_D^{-1}S_\omega)'(1)=V_b'(1;\omega)/V_b'(1;\omega)=1 .
\]
For $t>0$, let $w=w_D-e^{-\gamma t}b$ and $v=T_D^{-1}w$. Then $w$ solves the same forced equation as $w_D$, and
\begin{align*}
 e^{\gamma t}v'(t,1)&=m(t)-m_+(t)=0,\\
 w(0+)&=w_D(0+)-b(0)=w_0,\\
 \|M(b,T_D^{-1}b)\|_{L_t^2}
 &\lesssim\|B\widehat m_+\|_2\lesssim\|B\widehat m\|_2 ,
\end{align*}
by Lemma~\ref{rw17:strongtrace} for the second line and
Lemmas~\ref{rw17:extension} and~\ref{rw17:causal} for the last line. Adding the
estimate for $w_D$, we obtain \eqref{engt:initial}.

For uniqueness in the stated graph class, extend the difference $w_*$ by zero. Its time derivative has no point mass at zero since $w_*(0+)=0$. With $u=\mathcal F_t(e^{\gamma t}w_*)$, we have for almost every $\omega$
\[
 (-\nu T+Q)u=0,\qquad (T_D^{-1}u)'(1)=0 .
\]
The trace $u(1)$ exists by the derivative term of $M$. Applying \eqref{engt:weak} to $u-u(1)U_b$ gives $u=u(1)U_b$. Consequently $u(1)V_b'(1)=0$, and \eqref{engt:cwz} implies $u=0$.
\end{proof}

\begin{lemma}[Modal compatibility of physical initial data]\label{rw17:physical}
Every solenoidal $V_0\in H^2\cap H_0^1$ in the periodic pipe gives
clamped potentials $\Phi_0$ and toroidal data $\Omega_0$ such that
\[
 \sum_{n\ne0,\,l\ne0}
  \bigl(\|T\Phi_0\|_s^2+\|r\kappa S\Omega_0\|_s^2\bigr)
 \le C_s\|V_0\|_{H^2}^2 .
\]
\end{lemma}
\begin{proof}
\emph{Step 1. The poloidal datum.} In each mode, let $\Phi_0=-ir V_{r,0}$ and
$\Omega_0=(lrV_{\theta,0}-nV_{z,0})/\kappa^2$.
By $(rV_{r,0})'=-inV_{\theta,0}-ilrV_{z,0}$, we have
\[
 \Phi_0'= -nV_{\theta,0}-lrV_{z,0},
\]
so that both wall traces of $\Phi_0$ vanish. With the angular factor
restored, $\Phi_0$ is the projection of $-i(x_1V_{1,0}+x_2V_{2,0})$
and belongs to $H^2(D)\cap H^1_0(D)$. In particular it belongs to
the regular Dirichlet domain of $T$. By the vector Laplacian, we have
\[
 T\Phi_0=-ir(\Delta_lV_0)_r+2nl\Omega_0,\qquad
 |2nl\Omega_0|\le2L(|V_{\theta,0}|+|V_{z,0}|) .
\]
Since $r^{1-s}\le1$, the first term is bounded in $L^2_s$ by $\|\Delta_lV_0\|_2$. On the disk, by H\"older's inequality with
$r^{-2s}\in L^q$, $1<q<1/s$, and the two-dimensional Sobolev embedding, we have
$\|r^{-s}h\|_2\le C_s\|h\|_{H^1}$. We first sum over $n$ by angular Parseval and then use this inequality
on the Cartesian components of the axial coefficient $V_{0,l}$. Thus
\begin{align*}
 \sum_{n\ne0,l\ne0}\|2nl\Omega_{0,n,l}\|_s^2
 &\lesssim\sum_{l\ne0}L^2\|r^{-s}V_{0,l}\|_{L^2(D)}^2\\
 &\lesssim_s\|\partial_zV_0\|_{L_z^2H^1(D)}^2
 \lesssim_s\|V_0\|_{H^2}^2 .
\end{align*}
Combining the two bounds gives
\[
 \sum_{n\ne0,l\ne0}\|T\Phi_0\|_s^2\lesssim_s\|V_0\|_{H^2}^2 .
\]
For $W_0=T\Phi_0$, Dirichlet uniqueness gives
$T_D^{-1}W_0=\Phi_0$, hence $(T_D^{-1}W_0)'(1)=0$ as required in
Proposition~\ref{rw17:initial}. No trace of $W_0$ itself is needed.

\emph{Step 2. The toroidal datum.} For fixed $n,l$ the numerator in $\Omega_0$ is the $n$th coefficient of
\[
 l(x_1V_{2,0}-x_2V_{1,0})-nV_{3,0}.
\]
Both $1/\kappa^2$ and $\kappa$ are smooth Cartesian multipliers on the disk for $n\ne0$. Hence $\Omega_0$ and $\kappa\Omega_0$, with the angular factor restored, belong to $H^2(D)\cap H_0^1(D)$. In particular, the toroidal lift has Dirichlet data in the elliptic domain.
By the second identity in
\eqref{engrec:twist}, we have
\[
 r\kappa S\Omega_0
 =r\kappa\,\Omega[\Delta_lV_0]-\frac{2nlr}{\kappa^3}W_0 .
\]
For every modal vector $B$, by the Cauchy--Schwarz inequality and $2NLr\le N^2+L^2r^2=\kappa^2$, we have
\[
 |\kappa\Omega[B]|=
   \frac{|lr B_\theta-nB_3|}{\kappa}\le |B|,\qquad
 \frac{2NLr}{\kappa^3}\le\frac1\kappa\le1 .
\]
Since $r^{2(1-s)}\le1$ and $\kappa\ge N\ge1$, we obtain
\[
 \|r\kappa S\Omega_0\|_s
 \le \|\Delta_lV_0\|_2+\|W_0\|_s .
\]
Let $(\Delta V_0)_{n,l}$ denote the simultaneous axial and angular
Fourier projection in polar components. These projections are orthogonal
in $L^2$, since the two horizontal polarizations have the fixed shifts
$n+1$ and $n-1$. Therefore, we have
\begin{align*}
 \sum_{n\ne0,\,l\ne0}\|r\kappa S\Omega_0\|_s^2
 &\le 2\sum_{n\ne0,\,l\ne0}\big(\|(\Delta V_0)_{n,l}\|_2^2+
                                            \|W_0\|_s^2\big)\\
 &\le C_s\big(\|\Delta V_0\|_2^2+\|\partial_z V_0\|_{H^1}^2\big)
 \lesssim_s\|V_0\|_{H^2}^2 .
\end{align*}
These bounds include all nonaxisymmetric modes with nonzero axial frequency,
with constants independent of both mode numbers. This completes the proof of the lemma.
\end{proof}

\section{The flat axisymmetric evolution}\label{engax:time-section}

In this section, we treat the axisymmetric modes at a fixed nonzero axial frequency $l$. We use the reduction of Lemma~\ref{rw14:reduction}
 and the stationary Dirichlet and wall-moment estimates of
 Part~I. We fix a radial weight exponent $s$ and assume throughout this section that
\[
 L=|l|\ge\ell_0,\qquad 0<\nu\le\nu_0(s,\ell_0),\qquad
 \nu L^2\le2,\qquad \tfrac12\le s<1,\qquad a=s-1 .
\]
The cylindrical components of an axisymmetric field are independent of $\theta$, and passing to Cartesian components introduces only the angular orders $0$ and $\pm1$. We use the following radial norms and differential operators:
\begin{align*}
 \|u\|_j^2&=\int_0^1|u(r)|^2r^{1-2j}\,dr,
 & B&=\AxisPoloidalOp=\partial_r^2+r^{-1}\partial_r-k^2,\\
 K&=1+Lr,\qquad p=(1+L^2)^{1/2},
 & k&=(r^{-2}+L^2)^{1/2},\qquad D_k=(\partial_r,k).
\end{align*}
All scalar solutions are regular at $r=0$. We write $B_D^{-1}$ for the inverse of $B$ with zero Dirichlet data at $r=1$. Constants may depend on $s$, $\ell_0$ and fixed cutoffs. They are uniform in the viscosity, the mode number and the observation time.

By Lemma~\ref{rw14:reduction}, the velocity $V=(i\psi,v,Z)$ with force $(A,C,H)$ satisfies~\eqref{engax:sys}. Write $W=1-r^2$ and $P=\partial_t+ilW-\nu B$. We retain the notation
\[
 w=B\psi,\qquad \Phi=r\psi,\qquad
 S=\|Lr(A,H)\|_s,\qquad S_c=\|KC\|_s .
\]
The time-dependent problem requires both the forced response and the contribution of the initial traces.

\begin{proposition}[Axisymmetric initial-value estimate]\label{rw14:evolution}
Let $T>0$ and $0\le\gamma\le c\sqrt{\nu L}$, and let $V(0)\in H_l^2$ be solenoidal and satisfy the no-slip condition. For a force on $(0,T)$, we set
\[
 E_0=\|V(0)\|_{H_l^2}+\nu^{-1/2}\|e^{\gamma t}(S+S_c)\|_{L^2(0,T)}.
\]
If $E_0<\infty$, then the causal solution of \eqref{engax:sys} satisfies the following estimate, in which every time norm is taken on $(0,T)$ after multiplication by $e^{\gamma t}$:
\begin{align}
 &\|V\|_{L_t^\infty \VelocitySpace_s}+\sqrt\nu\|\nabla_lV\|_{L_t^2\VelocitySpace_s}
 +\nu^{5/6}L^{2/3}\|\nabla_l^2V\|_{L_t^2\ForcingSpace_s}
 +L\|\Phi\|_{L_t^2 Z_s}\notag\\
 &\hspace{12mm}+
 \sqrt{\nu p}\big\|(v'(1),(\Delta_l\Phi)(1))\big\|_{L_t^2}
 \le C_{s,\ell _0}E_0.\label{engax:time}
\end{align}
\end{proposition}

For the meridional flow, we first impose zero Dirichlet data on the vorticity. Green's formula then gives the slope of the associated displacement at the wall, and we cancel this slope by a homogeneous solution. Together with the scalar swirl estimate, this proves Proposition~\ref{rw14:evolution}.

Let \(P_z=-\nu B+il(\lambda-r^2)\) with \(z=-\gamma+i\omega=il(\lambda-1)\), and let
 \(b_0\) be the regular solution of \(P_z b_0=0\) with \(b_0(1)=1\).
 We set
\[
 J(r)=I_1(Lr)/I_1(L),\qquad M_b=(b_0,J)_0,\qquad
 A_b=p+(\nu/L)^{-1/3}+\sqrt{|\omega|/\nu} .
\]
 The Dirichlet slope and the normalized wall corrector are controlled
 by \eqref{engax:dual} and \eqref{engax:wallmom}, respectively.

\subsection{Initial data and Cartesian reconstruction}

\begin{lemma}[Causal meridional solution]\label{rw14:meridional}
Suppose that $V_r(0)$ and $Z(0)$ arise from the solenoidal no-slip datum of Proposition~\ref{rw14:evolution}, and let $E_m=\|V(0)\|_{H_l^2}+\nu^{-1/2}\|e^{\gamma t} S\|_{L^2(0,T)}$. For $V_m=(i\psi,0,Z)$, the sum on the left-hand side of \eqref{engax:time}, with the trace of the swirl omitted, is at most $C E_m$. The vorticity of $V_m$ is continuous at $t=0$ in $L_a^2$ for each fixed mode and viscosity.
\end{lemma}

\begin{proof}
\emph{Step 1. Continuation to negative times.} We extend the force by zero beyond $T$.
On $t>0$ let $w_D$ solve $Pw_D=il^2 A-lH'$ with $w_D(t,1)=0$
and initial value $w(0)$. We impose no boundary trace on $w(0)$.
Since $w=-i(\Delta_lV)_r$ and $r^{1-2a}\le r$ by $a\le0$, we have $\|w(0)\|_a\lesssim\|V(0)\|_{H_l^2}$. The elliptic moment of $w(0)$ vanishes, since $\psi'(0,1)=0$. For $t<0$, let $w_D$ be the
Dirichlet solution of
$(\partial_t+ilW+\nu B)w_D=0$ with $w_D(0)=w(0)$.
After time reversal, by the weighted coercive form of Lemma~\ref{rw14:dirichlet}, we have
\[
 \nu\int_{-\infty}^0 e^{2\gamma t}\|D_k w_D(t)\|_a^2\,dt
 \lesssim_s\|w(0)\|_a^2 .
\]
Since the traces match, no interface term appears at $t=0$. On the negative
half-line, the forward equation has the additional meridional force
\begin{align*}
 -2\nu B w_D&=il^2 A_- -l H_-',&
 A_-&=-2i\nu w_D,& H_-&=2\nu(w_D'+w_D/r)/l,\\
 \|Lr(A_-,H_-)\|_s&\lesssim\nu\|D_k w_D\|_a .
\end{align*}
Indeed, $il^2A_--lH_-'=2\nu L^2w_D-2\nu(w_D''+w_D'/r-w_D/r^2)=-2\nu Bw_D$, and the bound follows from $Lr|A_-|\le2\nu r\,k|w_D|$, $Lr|H_-|\le2\nu r(|w_D'|+k|w_D|)$ and $r^2r^{1-2s}=r^{1-2a}$.
Therefore, the $L^2_t$ norm of the weighted force is bounded by
$C\sqrt\nu\|w(0)\|_a$.

\emph{Step 2. The slope at the wall.} To justify the transform, we use
the argument of Lemma~\ref{rw17:match}. The form domain embeds compactly
in $L_a^2$ by $\|u\|_{a,r<\epsilon}\le\epsilon\|ku\|_a$
and Rellich's theorem on the complementary annulus. The energy estimate
and \eqref{engax:weak} exclude eigenvalues of $\nu B-ilW$
in $\Re z\ge-c\sqrt{\nu L}$. Reducing $c$ gives the weighted transform
first for smooth compactly supported forces and then by density.
Let $m(t)=e^{\gamma t}(w_D(t),J)_0$. By Green's identity,
$m(t)=e^{\gamma t}(B_D^{-1}w_D(t))'(1)$. By \eqref{engax:dual} and Plancherel's theorem, we have
\[
 L\int_{\mathbb R}(1+|\omega|)^{3/2}|\widehat m(\omega)|^2\,d\omega
 \lesssim E_m^2 .
\]
The moment is continuous at zero because $w_D$ is continuous in $L_a^2$
and $|(w_D,J)_0|\le\|w_D\|_a\|r^aJ\|_0$. Thus the $H^{3/4}$ trace is
$m(0)=(w(0),J)_0=\psi'(0,1)=0$. By Lemma~\ref{rw17:extension},
the zero extension $m_+=\mathbf1_{t>0}m$ satisfies the same bound.
The inverse transform of
$-\widehat m_+\, b_0/M_b$ is causal. Indeed, $M_b$ does not vanish
in the Laplace half-plane, and for smooth slopes with compact support in positive time, the polynomial bounds on the layer allow us to move the contour to the
right for negative times, as in the proof of Lemma~\ref{rw17:causal}. Translation, smoothing and density give
the assertion in the zero-trace space $H^{3/4}$. More explicitly, define
\[
 w_c=\mathcal F_t^{-1}\!\left[-\widehat m_+\,b_0/M_b\right],
 \qquad e^{\gamma t}w=e^{\gamma t}w_D+w_c\quad(t>0).
\]
Since $P_z b_0=0$ and $(b_0,J)_0=M_b$, we have
\[
 (P-\gamma)w_c=0,\qquad (w_c,J)_0=-m_+,\qquad
 e^{\gamma t}\psi'(t,1)=m(t)-m_+(t)=0\quad(t>0).
\]

\emph{Step 3. Continuity at $t=0$.} The Dirichlet solution is continuous at zero in $L_a^2$, since
the sectorial form is coercive. For the correction at fixed $\nu$ and $l$, let
$U_i=b_0(\omega_i)/M_b(\omega_i)$. We have
\[
 |(U_1,U_2)_a|\lesssim\min(A_{b,1},A_{b,2}) .
\]
Indeed, the wider unnormalized layer is bounded, and by
\eqref{engax:wallmom} and the Cauchy--Schwarz inequality with the weight
$1+(1-r)/h_b$, the narrower one has an $L^1$ norm of order $O(h_b)$ on the wall annulus. On $r<1/2$, the first moment bounds the
contribution after normalization by $C\sqrt{h_{b,1}h_{b,2}}$.
On the dyadic sets $|\omega|\asymp2^j$, we have $A_b\asymp_\nu2^{j/2}$ for large
$j$, so that the cross terms in the norm at any time are bounded by
\[
 C_\nu 2^{-|j-k|/4}a_j a_k,\qquad
 a_j=2^{3j/4}\|\widehat m_+\|_{L^2(|\omega|\asymp2^j)} .
\]
Include $|\omega|\le1$ as the lowest block. Since
\[
 \sum_{j,k\ge n}2^{-|j-k|/4}a_j a_k
 \lesssim\sum_{j\ge n}a_j^2\longrightarrow0 ,
\]
the partial inverse transforms converge uniformly in $t$ in $L_a^2$,
as in Lemma~\ref{rw17:strongtrace}. Hence $w_c$ is continuous, and its
vanishing on $t<0$ gives $w_c(0)=0$.

\emph{Step 4. The supremum in time.} Write $\widetilde w=e^{\gamma t}w$ and $\widetilde S=e^{\gamma t}S$ for
$t>0$. The comparison and correction estimates in the proof of
Corollary~\ref{rw14:noslip} apply separately. For the former we use
the matched force on the whole line, for the latter the bound on
$\widehat m_+$. Plancherel and restriction to $t>0$ give
\begin{align*}
 &(\nu L)^{1/4}\|\widetilde w\|_{L_t^2L_a^2}
  +\sqrt\nu\|k\widetilde w\|_{L_t^2L_a^2}
  +\nu^{5/6}L^{2/3}\|\widetilde w'\|_{L_t^2L_a^2}\\
 &\quad+\sqrt L\|e^{\gamma t}\sqrt K D_k\psi\|_{L_t^2L_a^2}
       +\sqrt{\nu p}\|\widetilde w(\cdot,1)\|_{L_t^2}
 \lesssim E_m .
\end{align*}
Let $J_0=L(1-r^2)/(1+L(1-r^2))$. The function $J_0w$ has zero wall
value. Since
\[
 B(J_0w)-J_0Bw=2(J_0'w)'-(J_0''-J_0'/r)w,\qquad J_0H'=(J_0H)'-J_0'H ,
\]
its equation has the additional sources
$-2\nu(J_0'w)'+\nu(J_0''-J_0'/r)w$ and $lJ_0'H$. With $u=1-r^2$, we have
\[
 J_0'=-\frac{2Lr}{(1+Lu)^2},\qquad
 J_0''-\frac{J_0'}{r}=-\frac{8L^2r^2}{(1+Lu)^3},
\]
so that $|J_0'|\le2L$ and $|J_0''-J_0'/r|\le8L^2$. More precisely,
\begin{align*}
 P(J_0w)&=ilF_1-F_2',\\
 F_1&=lJ_0A+\frac{lJ_0'H+\nu(J_0''-J_0'/r)w}{il},
 & F_2&=lJ_0H+2\nu J_0'w,\\
 \|(F_1,F_2)\|_a&\lesssim S+\nu L\|w\|_a .
\end{align*}
Testing against $J_0\widetilde w$ after multiplication by $e^{\gamma t}$ gives
\begin{align*}
 \frac{d}{dt}\|J_0\widetilde w\|_a^2
 +c_s\nu\|D_k(J_0\widetilde w)\|_a^2
 &\lesssim_s (\gamma+\nu L^2)\|\widetilde w\|_a^2+
                \nu^{-1}\widetilde S^2,\\
 \|J_0\widetilde w\|_{L_t^\infty L_a^2}^2
 &\lesssim_s \|w(0)\|_a^2+
    \sqrt{\nu L}\|\widetilde w\|_{L_t^2L_a^2}^2
   +\nu\|k\widetilde w\|_{L_t^2L_a^2}^2+
    \nu^{-1}\|\widetilde S\|_{L_t^2}^2\lesssim E_m^2 .
\end{align*}
Since $J_0^{-1}=1+[L(1-r^2)]^{-1}$ and $\psi(1)=0$,
Hardy's inequality at the wall yields
\[
 L\|\psi/J_0\|_a\lesssim_{\ell_0}\|D_k\psi\|_a,\qquad
 \|D_k\psi\|_a^2\lesssim_s\|J_0w\|_a\|\psi/J_0\|_a .
\]
By the elliptic energies at the exponents $a$ and $a+1=s$
and the Hardy inequality at the wall, we have
\[
 L\|D_k\psi\|_a+\|D_k\psi\|_s\lesssim\|J_0 w\|_a .
\]
For the second term, we use
\[
 \left\|\frac{\psi}{rJ_0}\right\|_s
 \lesssim_{\ell_0}
 \left\|\frac{\psi}{r}\right\|_{s,r<1/2}
 +\left\|\frac{\psi}{1-r}\right\|_{s,r>1/2}
 \lesssim_{s,\ell_0}\|D_k\psi\|_s ,
\]
which follows from the Hardy inequality at the wall by $\psi(1)=0$.
Since $lZ=-(\psi'+\psi/r)$ and the horizontal velocity has only the
Cartesian angular orders $\pm1$, we conclude that
\[
 \|V_m\|_{\VelocitySpace_s}
 \lesssim \|K D_k\psi\|_s
 \le \|D_k\psi\|_s+L\|D_k\psi\|_a
 \lesssim\|J_0w\|_a .
\]

\emph{Step 5. The Cartesian reconstruction.} Let $b_1=\psi'-\psi/r$.
Then $b_1'+2b_1/r=\psi''+\psi'/r-\psi/r^2=w+L^2\psi$, that is, $(r^2b_1)'=r^2(w+L^2\psi)$. By the regularity at the axis, we get
\begin{align*}
 r^2 b_1(r)&=\int_0^r t^2(w+L^2\psi)(t)\,dt,&
 \frac{b_1(r)}r&=\int_0^1 t^2(w+L^2\psi)(tr)\,dt,\\
 \psi''&=w+L^2\psi-b_1/r,& l Z'&=-w-L^2\psi .
\end{align*}
For $j=s,s-1$, we have
$\|f(t\cdot)\|_j^2=t^{2j-2}\int_0^t|f(u)|^2u^{1-2j}\,du\le t^{2j-2}\|f\|_j^2$, and by Minkowski's inequality,
\[
 \|b_1/r\|_j\le\int_0^1t^{1+j}\,dt\,\|w+L^2\psi\|_j=(2+j)^{-1}\|w+L^2\psi\|_j .
\]
By $lrZ=-(r\psi)'$ and $(\Delta_lV)_3=r^{-1}(rZ')'-L^2Z$, we obtain
\[
 lr(\Delta_l V)_3
 =(lrZ')'-lL^2rZ=-(rw)'-L^2(r\psi)'+L^2(r\psi)'=-(rw)' .
\]
For $j=s,a$ the elliptic energy yields
$L\|D_k\psi\|_j\lesssim_s\|w\|_j$. Combining the two weights with
coefficients $1,L$, respectively, gives
\[
 L\|K D_k\psi\|_s+\|K(\psi'',b_1/r)\|_s
 \lesssim_s\|Kw\|_s .
\]
In the Cartesian gradient of $\psi e_r$, the angular orders $\pm2$
have amplitude bounded by $|b_1|$, while the angular derivative
annihilates the zero mode. In the axial component,
\[
 L\|K Z'\|_s+L\|rZ''\|_s
 \le \|K(w+L^2\psi)\|_s+\|r(w'+L^2\psi')\|_s
 \lesssim \|Kw\|_s+\|rw'\|_s .
\]
Therefore, we have
\begin{align*}
 \|\nabla_l V_m\|_{\VelocitySpace_s}&\lesssim\|Kw\|_s,&
 \|\nabla_l^2 V_m\|_{\ForcingSpace_s}&\lesssim\|Kw\|_s+\|rw'\|_s,\\
 L\|\Phi\|_{Z_s}&\lesssim\sqrt L\|\sqrt K D_k\psi\|_a ,
\end{align*}
where the last bound follows from $\|\Phi\|_{Z_s}\lesssim\|K\Phi\|_s$ in this angular mode
and $LK\lesssim_{\ell _0} k^2$.
Using the time-integrated estimates of Step~4 and $\nu^{5/6}L^{2/3}\lesssim\sqrt\nu$ for the terms $\|Kw\|_s$ in the Hessian, we obtain the space-time bound and the integrated trace for $V_m$.

\emph{Step 6. The velocity equation at the axis and at the initial time.}
The elliptic estimate of Step~4 applied to a difference gives
\[
 \|V_m(t)-V_m(0)\|_{\VelocitySpace_s}
 \lesssim \|J_0(w(t)-w(0))\|_a\longrightarrow0 .
\]
Here $B_D^{-1}w(0)=-iV_r(0)$ by the Dirichlet condition. To check the
momentum equation, put $B_0=\partial_r^2+r^{-1}\partial_r-L^2$ and
\[
 ilp=H-(\partial_t+ilW)Z+\nu B_0Z-W'V_r .
\]
On $0<r<1$, Step~5 and Lemma~\ref{rw14:reduction} give
\[
 l B_0Z=-w'-w/r,\qquad p'=A-PV_r .
\]
After testing in time, the right sides belong to $L_a^2$ by Step~4.
Since $r^a\in L^3(D)$, we have $L_a^2\hookrightarrow L^{6/5}(D)
\hookrightarrow H^{-1}(D)$. The Laplacians of $Z$ and $V_r e_r$
belong to $H^{-1}(D)$ by Step~5, so the identities for these
Laplacians extend across the axis. Indeed, no nonzero distribution
supported at a point of the disk belongs to $H^{-1}(D)$.
For the time-tested pressure we obtain
\[
 |p(r)-p(1/2)|\le\|p'\|_a
      \left(\int_r^{1/2}u^{2a-1}\,du\right)^{1/2}
 \lesssim_a r^a\|p'\|_a,\qquad 0<r<1/2 .
\]
Thus $r|p(r)|\to0$, and integration by parts on annuli gives the
radial pressure gradient on the full disk. This proves the weak
velocity equation with the prescribed initial value.
\end{proof}

\begin{lemma}[Forced swirl with zero initial value]\label{evol:swirlzero}
 If \(Pv=C\) and \(v(0,\cdot)=0\), then the terms in
 \eqref{engax:time} for \(v e_\theta\) are bounded by
 \(C\nu^{-1/2}\|e^{\gamma t}KC\|_{L_t^2L_s^2}\).
 \end{lemma}
 \begin{proof}
 Extend $C$ by zero outside $(0,T)$. Denote by $\mathcal T$ the causal
 Dirichlet solution operator for $P$ with zero initial value.
 At $\gamma=0$, the real-part energy estimate gives square integrability
 in time at each fixed $\nu,L$. By Plancherel and \eqref{engax:swirl}
 with $j=s,a$, we have, with $\mathcal H=L^2(\mathbb R;L_s^2)$,
 \[
 \nu\|KB\mathcal T F\|_{\mathcal H}
 +\sqrt{\nu L}\|K\mathcal T F\|_{\mathcal H}
 \le C_s\|KF\|_{\mathcal H}.
 \]
 For $C_s\gamma/\sqrt{\nu L}\le1/2$, the map
 $u\mapsto\mathcal T(e^{\gamma t}C+\gamma u)$ is a contraction in
 $\|Ku\|_{\mathcal H}$. Its fixed point vanishes for $t<0$ and equals
 $e^{\gamma t}v$ for $t>0$ by uniqueness on finite time intervals.

For the supremum in time, let $\widetilde v=e^{\gamma t}v$ and
$f=|e^{\gamma t}C|+\gamma|\widetilde v|$, and let $H$ solve
$H_t-\nu BH=f$ with zero initial and wall values. By the scalar Kato
comparison, we have $|\widetilde v|\le H$, and by Plancherel's theorem in
\eqref{engax:swirl} with the weights $s$ and $a$, we have
$\|Kf\|_{L^2_tL_s^2}\lesssim\|e^{\gamma t}KC\|_{L^2_tL_s^2}$.
Let $U=H/r$, $m=3-2s>1$, $T_m=-\partial_r^2-mr^{-1}\partial_r+L^2$ and
$E_m=\|U'\|_m^2+L^2\|U\|_m^2$ with respect to $r^m dr$. Then
$U_t+\nu T_3U=f/r$. Taking the inner product with $T_mU$ and using the form bound in the proof of \eqref{engax:swirl}, we get
\[
 E_m'+c_s\nu\|T_m U\|_m^2\le C_s\nu^{-1}\|f\|_s^2,
 \qquad \|H/r\|_s=\|U/r\|_m\le\tfrac{2}{m-1}\|U'\|_m .
\]
Taking the inner product of the heat equation with $H$ in $L_a^2$, we also get
\[
 (\|H\|_a^2)'+c_s\nu L^2\|H\|_a^2\le C_s(\nu L^2)^{-1}\|f\|_a^2 .
\]
Integrating the two inequalities in time and using $H(0)=0$ and
$L\|f\|_a\le\|Kf\|_s$, we obtain
\[
 \sup_t(\|\widetilde v/r\|_s+L^2\|\widetilde v\|_a)
 \lesssim_s\nu^{-1/2}\|e^{\gamma t}KC\|_{L^2_tL_s^2}.
\]
For any regular $u$ with $u(1)=0$, the elliptic estimate and the integral
formula for $b_1/r$ in Lemma~\ref{rw14:meridional} yield
\begin{align*}
 L\|D_k u\|_j&\lesssim_s\|Bu\|_j,\qquad j=s,a,\\
 \|(u/r)'\|_j&\le (2+j)^{-1}\|Bu+L^2u\|_j,\qquad
 u''=Bu+L^2u-(u/r)' .
\end{align*}
Adding these estimates with coefficients $1,L$ gives
\[
 \|K(u'',(u/r)',L D_k u)\|_s\lesssim_s\|KBu\|_s .
\]
These terms control the Cartesian gradient in $\VelocitySpace_s$ and
the Hessian in $\ForcingSpace_s$ of $u e_\theta$. Indeed, the order-two
angular part of the horizontal gradient is proportional to $u'-u/r$.
For $u=v$ the azimuthal shear at the wall satisfies
\[
 p^{1/2}|v'(1)|\lesssim\|v''\|_{2,r>1/2}+p\|v'\|_{2,r>1/2} .
\]
This completes the proof of the lemma.
\end{proof}

\begin{lemma}[Swirl with prescribed initial velocity]\label{rw14:swirlin}
Let $v_0e_\theta\in H_l^2$ have zero wall trace, and let $Pv=0$ with $v(0,\cdot)=v_0$. Then the terms in \eqref{engax:time} for $ve_\theta$ are bounded by $C\|Bv_0\|_0$.
\end{lemma}

\begin{proof}
\emph{Step 1. An explicit approximation.} Let $g=e^{\nu tB}v_0$ be the Dirichlet heat solution,
and set
\begin{gather*}
 G=e^{-ilt}\cosh(ot)^{-2}\exp[b(t)r^2],\quad
 o=(1-i\operatorname{sgn}l)\sqrt{2\nu L},\\
 b=-o\tanh(ot)/(4\nu),\quad T=1+\nu L^2t^3.
\end{gather*}
We write $G=c(t)e^{br^2}$. Then $o^2=(1-i\operatorname{sgn}l)^2\,2\nu L=-4i\nu l$, and by $\partial_t\tanh(ot)=o(1-\tanh^2(ot))$, we have $b'=-o^2/(4\nu)+4\nu b^2$. By $G'=2brG$, $G''=(2b+4b^2r^2)G$ and $g_t=\nu Bg$, we get
\begin{align*}
 o^2&=-4i\nu l,& b'&=il+4\nu b^2,& c'/c&=-il+8\nu b,\\
 B(Gg)&=G\big[Bg+4brg'+(4b+4b^2r^2)g\big],\\
 P(Gg)&=G\big[(c'/c+il-4\nu b)g
            +(b'-il-4\nu b^2)r^2g-4\nu brg'\big]\\
 &=-4\nu b G r(g'-g/r).
\end{align*}
In particular, $(Gg)(0)=v_0$ and $(Gg)(t,1)=0$. Let $N=\|Bv_0\|_0$. Taking the inner product of
the heat equation for $Bg$ with $Bg$, we get
\[
 \|Bg(t)\|_0^2+2\nu\int_0^t\|D_k Bg\|_0^2ds=N^2,
\]
first for finite sums of Dirichlet eigenfunctions and then by
approximation in the graph norm of $B$.

\emph{Step 2. The phase.} Let
$t_1=\sqrt{2\nu L}\,t$. For $l>0$, we have $ot=(1-i)t_1$, and by $\tanh(x-ix)=(\sinh 2x-i\sin 2x)/(\cosh 2x+\cos 2x)$, we get
\[
 -\Re b=\frac{\sqrt{2\nu L}}{4\nu}
 \frac{\sinh(2t_1)-\sin(2t_1)}{\cosh(2t_1)+\cos(2t_1)}
 \asymp\sqrt{L/\nu}\min(t_1^3,1).
\]
For $l<0$, the same computation applies to the complex conjugate. For $t_1\le1$, we take the maximum of $r^j\exp(-c\nu L^2t^3r^2)$ on $[0,1]$.
For $t_1\ge1$, we have
\[
 |c(t)|\lesssim e^{-2t_1},\qquad
 T^{j/2}r^j\exp(-c\sqrt{L/\nu}\,r^2)\lesssim_j 1+t_1^{3j/2}.
\]
Since $|\tanh(ot)|\lesssim\min(t_1,1)$, in both cases, we obtain
\[
 |r^jG|\le C_j T^{-j/2}e^{-\sqrt{\nu L}t},\qquad |b(t)|\le CLt .
\]

\emph{Step 3. The residual.} Let $d_g=g'-g/r$. By the elliptic integral for $d_g/r$ and the graph bound for the heat equation, we have
$\|d_g/r\|_0+L\|d_g\|_0\lesssim N$. The cancellation at the axis gives
\[
 r^{-s}K r d_g=r^{2-s}(d_g/r+L d_g).
\]
Taking $j=2-s$ in the phase bound and using the substitution $u=\nu L^2t^3$ in the time integral, we get
\begin{align*}
 \|KP(Gg)\|_s &\lesssim N\nu Lt\,T^{(s-2)/2} e^{-\sqrt{\nu L}\,t},\\
 \|e^{\gamma t}K P(Gg)\|_{L_t^2 L_s^2}^2
 &\lesssim N^2\nu^2 L^2\int_0^\infty t^2(1+\nu L^2t^3)^{s-2}\,dt
 =\frac{\nu N^2}{3(1-s)} .
\end{align*}

\emph{Step 4. The derivatives of the phase.} Let $\xi=(1+s)/2$. By the Sobolev
inequality $\|r^{-\xi}u\|_0\lesssim\|u\|_{H^1(D)}$ on the disk
for the Cartesian first derivatives, we have
\[
 \|r^{-\xi}(g/r,Lg,g')\|_0+\|r^{1-\xi}(L^2g,Lg')\|_0\lesssim N .
\]
If one derivative falls on the phase in the gradient or in the Hessian, then, extracting the factor
$r^{(3-s)/2}$ from $G$, we bound its contribution by
\[
 CN LtT^{(s-3)/4}e^{-\sqrt{\nu L}t} .
\]
If two derivatives fall on the phase, then by
$r^{2-s}Kg=r^{3-s}(g/r+Lg)$ and
$L\|(g/r,Lg)\|_0\lesssim N$, the contribution is bounded by
\[
 CN L t^2T^{(s-3)/2}e^{-\sqrt{\nu L}t} .
\]
The term in $\partial_r^2G$ that is linear in $b$ is bounded as for one derivative, with $g/r$ in place of $g'$.
With $t_2=(\nu L^2)^{1/3}t$, the two time integrals, after the prefactors
$\sqrt\nu$ and $\nu^{5/6}L^{2/3}$, are bounded by the
$L_{t_2}^2$ norms of $t_2(1+t_2^3)^{(s-3)/4}$ and
$t_2^2(1+t_2^3)^{(s-3)/2}$, respectively, which are finite for $s<1$.
For the velocity itself, the weighted embedding and $r^{1-s}\le1$ give
\[
 \|e^{\gamma t}(Gg)e_\theta\|_{\VelocitySpace_s}
 \lesssim_s \|(g/r,Lg)\|_s+L^2\|g\|_0\lesssim_s N .
\]
For the derivative terms in which the phase is undifferentiated, apply
the spatial estimate of Lemma~\ref{evol:swirlzero} to $g(t)$ for $t>0$.
Since $r^{-s}K\le r^{-1}+L$,
\[
 \sqrt\nu\|K(g'',(g/r)',L D_k g)\|_{L_t^2L_s^2}
 \lesssim_s\sqrt\nu\|KBg\|_{L_t^2L_s^2}
 \lesssim \sqrt\nu\|D_k Bg\|_{L_t^2L_0^2}\le N .
\]
Here $\nu^{5/6}L^{2/3}\le2^{1/3}\sqrt\nu$, and $e^{\gamma t}|G|$ is bounded.
At the wall, $(Gg)'=Gg'$. By the trace inequality on a collar of width $p^{-1}$ and the
heat dissipation, we have
\[
 \sqrt\nu\sqrt p\|e^{\gamma t}(Gg)'(1)\|_{L_t^2}\lesssim N .
\]
Applying Lemma~\ref{evol:swirlzero} to $v-Gg$, which satisfies $P(v-Gg)=-P(Gg)$ and $(v-Gg)(0)=0$, we complete the proof.
\end{proof}

\begin{proof}[Proof of Proposition~\ref{rw14:evolution}]
Lemma~\ref{rw14:meridional} gives the bounds for the radial and axial components. The swirl is the sum of the solutions in Lemmas~\ref{evol:swirlzero} and~\ref{rw14:swirlin}, and its initial contribution satisfies $\|Bv_0\|_0\lesssim\|V(0)\|_{H_l^2}$. By the divergence condition and the no-slip condition, we have $V_r'(1)=0$, so that the two wall traces in \eqref{engax:time} give the horizontal shear and the trace of the normal Laplacian. Approximating the force and applying Plancherel's theorem in the original axial period, we obtain the same estimate after square summation.
\end{proof}

\section[Flat evolution at low axial frequencies]{From the flat resolvent to the low axial frequency evolution}
\label{engb:bridge}
We write \(\kappa^2=n^2+L^2r^2\), \(k=\kappa/r\), \(p=\kappa(1)\),
  \(D_k=(\partial_r,k)\), \(S=\Delta_{n,l}+2L^2r\kappa^{-2}\partial_r\)
  and \(\vartheta=L^2r^2/\kappa^2\). The scalar wall trace constructed
  in Section~\ref{engt:section}
gives the initial-value estimate for the poloidal equation. We couple this estimate to the toroidal equation and then recover the velocity. We consider $N=|n|\ge1$,
$\ell_0\le L=|l|$ and $\nu L^2\le2$, since the axial and angular zero modes are treated separately. Integrals without an indicated measure are taken with respect to
$r\,dr$, and the angular derivative in the velocity norms acts on Cartesian
components. We fix $s=1/2$ whenever we use the five regional estimates
for the coupled velocity, while the separate scalar and kinematic estimates below
allow $1/2\le s<1$. Throughout, $0<\nu\le\nu_0(s,\ell_0)$ and
$0\le\gamma\le c_s\sqrt{\nu L}$, with $c_s$ sufficiently small. Constants may depend on $s$ and $\ell_0$.

\subsection{The toroidal estimates}
\label{engb:toroidal}
We write $u=\kappa o$, $g=\kappa F$ and
$H=-\kappa S\kappa^{-1}=-\partial_r^2-r^{-1}\partial_r+k^2+P$, where
$P=L^2(2N^2+L^2r^2)/\kappa^4$, and we consider the Dirichlet problem
\[
 (\partial_t+il(1-r^2)-\nu S)o=F,\qquad o(t,1)=0,\quad o(0)=o_0 .
\]
We write $\mathcal O_\gamma(o)=\mathcal O(e^{\gamma t}o)$, where
\begin{align*}
 \mathcal O(o)={}&L\|\kappa^2 o\|_{L^\infty_tL_s^2}
 +\sqrt\nu L\|\kappa^2 D_k o\|_{L^2_tL_s^2}
 +\nu^{5/6}L^{5/3}\|r\kappa S o\|_{L^2_tL_s^2}.
\end{align*}

\begin{lemma}[Ordinary toroidal forcing]\label{rw18:tordinary}
If $o_0=0$, then
\[
 \mathcal O_\gamma(o)\lesssim\nu^{-1/2}L\|e^{\gamma t}r\kappa F\|_{L^2_tL_s^2}.
\]
\end{lemma}
\begin{proof}
\emph{Step 1. The first derivatives.} Let $\sigma=s-1\in[-1/2,0)$.
In the resolvent equation $(\nu H+iy)u=g$ with $y=l(\xi-r^2)$, $\xi=1+\omega/l$, let $R$ and $\eta$ be
as in \eqref{engt:weak}, and let $\Gamma=\nu/\eta^2$. Taking the real part and the
signed imaginary part of the inner product with $r^{-2\sigma}u$, we get
\[
 \Gamma\|u\|_\sigma+\sqrt{\nu\Gamma}\|D_k u\|_\sigma+
 \sqrt\Gamma\|\sqrt{|y|}u\|_\sigma\lesssim\|g\|_\sigma.
\]
Indeed, let $U=\|u\|_\sigma$, $E=\|D_k u\|_\sigma$, $G=\|g\|_\sigma$ and $I=\{|r-R|\le2\eta\}$. Since $|\sigma|\le1/2$ and $P\ge0$, the real part gives $\nu E^2\lesssim GU$. For $\xi\in[0,1]$, the sign cutoff has derivative $O(1/\eta)$ in $I$ and $|y|\lesssim\Gamma$ there. For exterior $\xi$ the constant sign retains the full potential. In both cases $|y|\gtrsim\Gamma$ off $I$, and Step~3 of Lemma~\ref{rw17:dirichlet} applies with $s=\sigma$ since the weight is comparable to a constant on each annulus of bounded radius ratio. Thus
\begin{align*}
 \Gamma U^2
 &\lesssim \nu E^2+\int_{I^c}|y||u|^2 r^{1-2\sigma}\,dr\\
 &\lesssim GU+\nu E^2+\nu EU/\eta
 \le C_\epsilon GU+\epsilon\Gamma U^2 .
\end{align*}
Absorption gives $\Gamma U\lesssim G$. The signed identity now bounds the full potential integral by $C G^2/\Gamma$, including the omitted part $O(\Gamma U^2)$ in the interior case. By
$\Gamma^{3/2}=\sqrt\nu L(R+\eta)$ and
$r^2\lesssim(R+\eta)^2+|y|/L$, we also have
\[
 \nu L\|ru\|_\sigma\|D_k u\|_\sigma\lesssim\|g\|_\sigma^2 .
\]

\emph{Step 2. The elliptic operators.} Let $A_N=-\partial_r^2-r^{-1}\partial_r+N^2/r^2$
and $d_N=u'-Nu/r$. By $(r^{N+1}d_N)'=r^{N+1}(u''+u'/r-N^2u/r^2)$ and the regularity at the axis, we have
\begin{align*}
 (r^{N+1}d_N)'&=-r^{N+1}A_Nu,&
 \frac{d_N(r)}{r}&=-\int_0^1v^{N+1}(A_Nu)(vr)\,dv,\\
 \|f(v\,\cdot)\|_\sigma^2
 &=v^{2\sigma-2}\int_0^v|f(r)|^2r^{1-2\sigma}\,dr,&
 \|d_N/r\|_\sigma&\le\frac{\|A_Nu\|_\sigma}{N+1+\sigma},
\end{align*}
where the last bound follows from Minkowski's inequality and $\int_0^1v^{N+1}v^{\sigma-1}\,dv=(N+1+\sigma)^{-1}$.
Let $U=L^2+P$ and $a=r^{-\sigma}\sqrt U$. Since $k^2=N^2/r^2+L^2$, we have
$H=A_N+U$. By $N^2=(1-\vartheta)\kappa^2$ and $2N^2+L^2r^2=(2-\vartheta)\kappa^2$, we have
\[
 r(\log\sqrt P)'=\frac{\vartheta}{2-\vartheta}-2\vartheta\in[-1,0],\qquad
 \frac{ra'}{a}=-\sigma+\frac PU\,r(\log\sqrt P)'\in[-1,\tfrac12],
\]
so that $|ra'/a|\le1\le N$. Integrating by parts and completing the square, we obtain
\begin{align*}
 \Re(A_Nu,Uu)_\sigma
 &=\int_0^1\left(|(au)'|^2+
          [N^2/r^2-|a'/a|^2]|au|^2\right)r\,dr\ge0,\\
 \|Hu\|_\sigma^2
 &=\|A_Nu\|_\sigma^2+2\Re(A_Nu,Uu)_\sigma+\|Uu\|_\sigma^2
 \ge\|A_Nu\|_\sigma^2 .
\end{align*}

\emph{Step 3. The second derivatives.} In the imaginary part of the weighted integration by parts, the
term $(Nu/r)\bar u$ is real. By $y'=-2lr$, we get
\begin{align*}
 2\nu|\Re(Hu,iyu)_\sigma|
 &\le 4\nu L\|ru\|_\sigma\|D_k u\|_\sigma
      +4\nu|\sigma|\|d_N/r\|_\sigma\|yu\|_\sigma\\
 &\le C\|g\|_\sigma^2+
       \frac{2|\sigma|}{N+1+\sigma}
          (\nu^2\|Hu\|_\sigma^2+\|yu\|_\sigma^2),
\end{align*}
where $2|\sigma|/(N+1+\sigma)\le2/3$ by $N\ge1$ and
$-1/2\le\sigma<0$. Expanding $\|g\|_\sigma^2=\|\nu Hu+iyu\|_\sigma^2$, we obtain
\[
 \nu\|Hu\|_\sigma+\Gamma\|u\|_\sigma\lesssim\|g\|_\sigma .
\]
For the shifted equation, we replace $g$ by $g+\gamma u$ and take
$\gamma/\Gamma$ sufficiently small.

\emph{Step 4. The evolution.} First take smooth compactly supported data.
The Dirichlet operator $-\nu H-il(1-r^2)$ on $L^2(r\,dr)$ generates a compact analytic semigroup. Its eigenfunctions are regular at the axis. The real part excludes eigenvalues in $\Re z\ge0$ and Step~3 excludes them in $-2\gamma\le\Re z\le0$ after decreasing $c_s$. Thus the weighted solution is square integrable at fixed parameters. Put $u_\gamma=e^{\gamma t}u$, $g_\gamma=e^{\gamma t}g$. By Plancherel and $\Gamma\ge\sqrt{\nu L}$,
\[
 \nu\|Hu_\gamma\|_{L_t^2L_\sigma^2}
 +\sqrt{\nu L}\|u_\gamma\|_{L_t^2L_\sigma^2}
 \lesssim\|g_\gamma\|_{L_t^2L_\sigma^2}.
\]
For $j=\sigma,\sigma+1$ we have $|j|<1$. Completing the square with $r^{-j}$ gives
\[
 \Re(Hu,k^2u)_\sigma=N^2\Re(Hu,u)_{\sigma+1}
 +L^2\Re(Hu,u)_\sigma\gtrsim_s\|kD_k u\|_\sigma^2 .
\]
Testing against $k^2u_\gamma$, we therefore obtain
\begin{align*}
 \tfrac12\partial_t\|ku_\gamma\|_\sigma^2
 +c_s\nu\|kD_k u_\gamma\|_\sigma^2
 &\le \|g_\gamma+\gamma u_\gamma\|_\sigma\|k^2u_\gamma\|_\sigma,\\
 \|ku_\gamma\|_{L_t^\infty L_\sigma^2}
 +\sqrt\nu\|(Hu_\gamma,kD_k u_\gamma)\|_{L_t^2L_\sigma^2}
 &\lesssim\nu^{-1/2}\|g_\gamma\|_{L_t^2L_\sigma^2}.
\end{align*}
Here $\gamma\|u_\gamma\|_{L_t^2L_\sigma^2}\lesssim\|g_\gamma\|_{L_t^2L_\sigma^2}$, so no comparison of $\gamma$ with $\nu L^2$ is needed. Approximation extends the estimate to the stated forcing space. Since $\|u\|_\sigma=\|ru\|_s$,
$rk=\kappa$, $|\kappa'/\kappa|\le k$ and
$\nu^{5/6}L^{2/3}\lesssim\sqrt\nu$, this proves the lemma.
\end{proof}

\begin{lemma}[Homogeneous toroidal initial data]\label{rw18:tinitial}
If $F=0$ and $o_0$ belongs to the regular Dirichlet elliptic domain
and satisfies $r\kappa So_0\in L_s^2$, then
\[
                 \mathcal O_\gamma(o)\lesssim\|r\kappa S o_0\|_s .
\]
\end{lemma}
\begin{proof}
\emph{Step 1. An explicit approximation.} Let $\sigma=s-1$, $u_0=\kappa o_0$ and $M_0=\|Hu_0\|_\sigma$.
As in Step~4 of the proof of Lemma~\ref{rw18:tordinary}, we have
$\|kD_k u_0\|_\sigma\lesssim M_0$. Let
$\mu=\sqrt{\nu L}$, $\alpha=(1-i\operatorname{sgn}l)\sqrt{2\nu L}$,
$b=-\alpha\tanh(\alpha t)/(4\nu)$ and
$G_0=e^{-(\nu L^2+il)t}e^{br^2}/\cosh(\alpha t)$.
By $\alpha^2=-4i\nu l$ and $\partial_t\log\cosh(\alpha t)=\alpha\tanh(\alpha t)=-4\nu b$, we have
\begin{align*}
 b'&=il+4\nu b^2,\qquad
 \partial_t\log G_0=-(\nu L^2+il)+4\nu b+b'r^2,\\
 (\partial_r^2+r^{-1}\partial_r)G_0
 &=(4b+4b^2r^2)G_0,\qquad \partial_rG_0=2brG_0 .
\end{align*}
Since $G_0(0,r)=1$ and $b'-il-4\nu b^2=0$, by the product rule, we get
\[
 R_0=(\partial_t+il(1-r^2)+\nu H)(G_0u_0)
     =\nu G_0(H-L^2)u_0-4\nu brG_0 u_0' .
\]

\emph{Step 2. The time norms.} We prove that, uniformly in $0\le r\le1$,
\[
 \|e^{\gamma t}G_0\|_{L_t^2}\lesssim(\sqrt\nu L)^{-1},\quad
 \|e^{\gamma t}br G_0\|_{L_t^2}\lesssim\nu^{-1/2},\quad
 \|e^{\gamma t}b^2r^2G_0\|_{L_t^2}\lesssim\nu^{-5/6}L^{1/3}.
\]
Let $a=\sqrt{2\nu L}$ and $t_1=at$. For $l>0$, we have $\alpha t=(1-i)t_1$, and the case $l<0$ follows by complex conjugation. By
\[
 |\cosh(\alpha t)|^2=\tfrac12(\cosh(2t_1)+\cos(2t_1)),\quad
 -\Re b=\frac{a}{4\nu}
           \frac{\sinh(2t_1)-\sin(2t_1)}{\cosh(2t_1)+\cos(2t_1)},
\]
we have
\[
 -\Re b\gtrsim(a/\nu)\min(t_1^3,1),\qquad
 |b|\lesssim (a/\nu)\min(t_1,1) .
\]
Indeed, for $t_1\le1$, we use the
Taylor expansion $\sinh(2t_1)-\sin(2t_1)=\tfrac83t_1^3+O(t_1^7)$ at zero and the continuity, and for $t_1\ge1$, we divide the numerator
and the denominator by $e^{2t_1}$. Therefore,
$e^{\gamma t}|G_0|\lesssim e^{-\nu L^2t}$ for $\gamma\le c_s\mu$,
which gives the first bound. For $t_1\le1$ and $r>0$, we have
\begin{align*}
 \int_{at\le1}|e^{\gamma t}brG_0|^2dt
 &\lesssim L^2r^2\int_0^\infty t^2e^{-c\nu L^2r^2t^3}dt
 \lesssim\nu^{-1},\\
 \int_{at\le1}|e^{\gamma t}b^2r^2G_0|^2dt
 &\lesssim L^4r^4\int_0^\infty t^4e^{-c\nu L^2r^2t^3}dt
 \lesssim\nu^{-5/3}L^{2/3}r^{2/3}.
\end{align*}
Both integrands vanish at $r=0$. For $at\ge1$ and $j=1,2$, by the Gaussian
decay in $r$ and the exponential decay in $t$, we have
\[
 \|(br)^j e^{\gamma t}G_0\|_{L^2(at\ge1)}
 \lesssim a^{-1/2}(a/\nu)^{j/2}
       \sup_{y\ge0}y^je^{-cy^2},\qquad y=\sqrt{a/\nu}\,r .
\]
For $j=1$, the right-hand side is $C\nu^{-1/2}$. For $j=2$, it is
$C\nu^{-3/4}L^{1/4}=C\nu^{-5/6}L^{1/3}(\nu/L)^{1/12}\lesssim_{\ell_0}\nu^{-5/6}L^{1/3}$, since $\nu/L\le1/\ell_0$ for $\nu\le1$.

\emph{Step 3. The residual and the lift.} We write $\|f\|_{2,\sigma,\gamma}=\|e^{\gamma t}f\|_{L^2_tL_\sigma^2}$.
By $k\ge L$ and $\|kD_k u_0\|_\sigma\lesssim M_0$, we have
\begin{align*}
 \|R_0\|_{2,\sigma,\gamma}
 &\lesssim \frac{\sqrt\nu}{L}\|(H-L^2)u_0\|_\sigma
            +\sqrt\nu\|u_0'\|_\sigma
 \lesssim \frac{\sqrt\nu}{L}M_0 .
\end{align*}
The correction $o-\kappa^{-1}G_0u_0$ has zero initial value and solves the toroidal equation with the force $-\kappa^{-1}R_0$. By Lemma~\ref{rw18:tordinary}, it is bounded
by $C\nu^{-1/2}L\|R_0\|_{2,\sigma,\gamma}\lesssim M_0$.
For the lift, the terms of order zero and one in $\mathcal O_\gamma$
are bounded by
\[
 C\left(L\|ku_0\|_\sigma+\|kD_k u_0\|_\sigma\right)\lesssim M_0,
\]
where we used $|\kappa'|/\kappa\le k$. For the remaining term, by
\[
 H(G_0u_0)=G_0Hu_0-4brG_0u_0'-(4b+4b^2r^2)G_0u_0
\]
and the three time norms of Step~2, we have
\begin{align*}
 \nu^{5/6}L^{5/3}\|H(G_0u_0)\|_{2,\sigma,\gamma}
 &\lesssim (\nu L^2)^{1/3}M_0+
       \nu^{1/3}L^{5/3}\|(u_0',u_0/r)\|_\sigma+L^2\|u_0\|_\sigma\\
 &\lesssim M_0 ,
\end{align*}
where we used $r^{-1}\le k$, $L\le k$ and $\nu L^2\le2$. Adding the correction, we complete the proof.
\end{proof}

\begin{lemma}[Toroidal forcing with zero wall trace]\label{rw18:tstrong}
If $o_0=0$ and $F(t,1)=0$ for a.e.\ $t>0$, then
\[
 \mathcal O_\gamma(o)\lesssim\frac{\sqrt L}{N}
       \|e^{\gamma t}\kappa^{5/2}D_k F\|_{L^2_tL_s^2}.
\]
\end{lemma}
\begin{proof}
\emph{Step 1. The stationary estimate.} Let $a=r^{-s}\kappa$,
$m=r^{-s}\kappa^{3/2}$, $b=r^{1-s}$ and
$J_0=\|mD_k g\|\asymp\|\kappa^{5/2}D_k F\|_s$, and let $Hv=u$, $v(1)=0$.
By Lemma~\ref{seriesI:stationary-swirl} and its elliptic estimate we have
\begin{align*}
 (\nu L)^{1/4}\|au\|+\sqrt\nu\|aD_k u\|
 +\nu^{1/6}L^{1/3}\|rau\|&\lesssim J_0/(N\sqrt L),\\
 L\|mD_k v\|&\lesssim J_0/N .
\end{align*}
For clarity, the second bound uses the following scaling. By conjugation take
$l=L$. For $|\xi|=|1+\omega/l|\le2$ use $R,K,d,q$ from
Lemma~\ref{rw18:scaled}, and put $y=r/R$,
$m_y=y^{-s}\kappa(Ry)^{3/2}$, $k_y=\kappa(Ry)/y$.
If $H_y$ is the rescaling of $R^2H$, then
\[
 (dH_y+iq)[LR^2u(Ry)]=g(Ry),\qquad
 H_y[Lv(Ry)]=LR^2u(Ry).
\]
In the proof of \eqref{engb:scaled} the form now has measure $y\,dy$
and multiplier $m_y^2$. Indeed $|m_y'|/(k_y m_y)\le
\max\{s,1/\sqrt3\}<1$ and $0\le R^2P(Ry)\lesssim k_y^2$.
The extra potential has zero imaginary part against a real multiplier
and its bilinear form is bounded by the product of the two weighted
gradient norms. Thus the dual estimate there, with
$D_y=(\partial_y,k_y)$, gives
\[
 KLR^s\|mD_k v\|=K\|m_yD_y[Lv(Ry)]\|_{L^2(y\,dy)}
 \lesssim\|m_yD_y[g(Ry)]\|_{L^2(y\,dy)}=R^sJ_0 .
\]
Here $K\ge N$. For $|\xi|>2$ the constant-sign estimate following
\eqref{engb:scaled} gives $L|\xi|\|mu\|\lesssim\|mg\|$.
Testing $Hv=u$ against $m^2v$ gives
$L\|mD_kv\|\lesssim L\|mu\|/p\lesssim J_0/(p^2|\xi|)$.

\emph{Step 2. The second derivatives.} The operator $H_b=H-2(b'/b)\partial_r$ is symmetric with respect to $b^2r\,dr$. Taking the inner product of the resolvent equation with $H_bu$, integrating by parts with $g(1)=0$ and using that
the real part of the imaginary potential contributes only through its derivative, we get
\[
 \nu\|bHu\|^2\lesssim\|bD_k g\|\|bD_k u\|
 +L\|rbu\|\|bD_k u\|+\gamma\|bD_k u\|^2+\nu\|b'u'\|^2.
\]
By $b/a\le1/p$, $b/m\le1/(p\sqrt N)$, $rb\le ra/L$ and
$|b'|\lesssim a/N$, after multiplication by $\nu^{2/3}L^{4/3}$,
the four terms, relative to $J_0^2/N^2$, are bounded by constants times
\[
 \nu^{1/6}L^{5/6}\sqrt N/p^2,\qquad 1/p,\qquad
 \nu^{1/6}L^{5/6}/p^2,\qquad \nu^{2/3}L^{1/3}/N^2 ,
\]
respectively, and all of them are uniformly bounded.

\emph{Step 3. The evolution.} We take the inner product of the evolution equation with
$a^2u$. By $u=Hv$, integration by parts
and $a^2/m=m/\kappa$, the source term satisfies
$|(g,u)_{a^2rdr}|\lesssim N^{-1}J_0\|mD_k v\|$.
Integrating in time and using the Fourier estimates of Step~1 for this term and for $\gamma\|au\|^2$, we obtain the bound of the lemma,
including the supremum in time.
\end{proof}

\subsection{Coupled response and the velocity supremum}

For the remainder of this section, we use the radial operators
\(T=\Delta_{n,l}-2L^2r\kappa^{-2}\partial_r\) and
\(S=\Delta_{n,l}+2L^2r\kappa^{-2}\partial_r\), the quantities
\(\kappa^2=n^2+L^2r^2\), \(k=\kappa/r\), \(p=\kappa(1)\),
\(c=4n^2/\kappa^2\), \(\vartheta=L^2r^2/\kappa^2\) and \(D_k=(\partial_r,k)\).
We write \(W=T\Phi\), \(\PoloidalSize=M(W,\Phi)\) with the scalar norm of
Section~\ref{engt:section}, and \(\ToroidalSize=\sqrt\nu L\|\kappa^2D_k\Omega\|_s\)
in the scalar estimates. The velocity and forcing spaces are those
defined in Section~\ref{seriesII:intro}.

\begin{lemma}[Evolution estimates for the modal scalars]\label{rw18:timexy}
Let $s=1/2$. We call $(w_0,o_0)$ compatible if they satisfy the
initial hypotheses of Proposition~\ref{rw17:initial} and
Lemma~\ref{rw18:tinitial}, respectively. Write $V_0$ for the velocity
reconstructed from $\Phi_0=T_D^{-1}w_0$ and $\Omega_0=o_0$.
For a physical force $F$ and compatible data $(w_0,o_0)$, we define
\[
 {\cal D}_\gamma=\|w_0\|_s+\|r\kappa So_0\|_s
       +\nu^{-1/2}\|e^{\gamma t}F\|_{L^2_t\ForcingSpace_s}.
\]
Then the causal solution of the time-dependent system \eqref{engb:couple},
with $z$ replaced by $\partial_t$, satisfies
\[
 \|e^{\gamma t}(\PoloidalSize+\ToroidalSize)\|_{L_t^2}+\mathcal O_\gamma(\Omega)
 \lesssim_s {\cal D}_\gamma .
\]
\end{lemma}
\begin{proof}
\emph{Step 1. Zero initial data.} Let the force be smooth, and take $L_0=L$
in Proposition~\ref{rw18:physicalplane}. Take $c_s\le\epsilon_1$, with
$\epsilon_1$ as in Lemma~\ref{rw18:real}, and decrease $c_s$ so that
$\gamma<1$ for $\nu L^2\le2$. Then
$\gamma\le c_s\sqrt{\nu L}\le\epsilon_1\sqrt{\nu L_0}$.
By Lemma~\ref{rw18:inversion}, the inverse transform along
$\Re z=-\gamma$ gives the solution supported in $t\ge0$; see also
Chen, Wei and Zhang \cite[Section~8]{CWZpipe} for the spectral exclusion.

We extend the velocity and the force by zero to $t<0$ and write
$\widehat h_\gamma(\omega)=\mathcal F_t(e^{\gamma t}h)(\omega)$.
Since $V(0)=0$, the derivative of the extension has no point
mass at zero. On the line $z=-\gamma+i\omega$, we have
\[
 \mathcal F_t(e^{\gamma t}\partial_t V)=z\widehat V_\gamma,
 \qquad (z-G_l)\widehat V_\gamma=\mathbb P_l\widehat F_\gamma ,
\]
where $G_l$ is the flat velocity generator, and $\mathbb P_l$ removes
the pressure gradient.
By the toroidal bound in Lemma~\ref{rw18:coupled} and Plancherel's theorem, we get
\begin{align*}
 \sqrt\nu L\|\kappa^2D_k\widehat\Omega_\gamma(\omega)\|_s
 &\lesssim \nu^{-1/2}\|\widehat F_\gamma(\omega)\|_{\ForcingSpace_s},\\
 \nu L^2\int_0^\infty e^{2\gamma t}\|\kappa^2D_k\Omega(t)\|_s^2\,dt
 &=\frac{\nu L^2}{2\pi}\int_{\mathbb R}
       \|\kappa^2D_k\widehat\Omega_\gamma(\omega)\|_s^2\,d\omega
 \lesssim\nu^{-1}\|e^{\gamma t}F\|_{L^2_t \ForcingSpace_s}^2 .
\end{align*}
Applying Plancherel to each of the four terms of $\PoloidalSize$
and passing to the limit in the forcing norm gives the estimate for $\PoloidalSize+\ToroidalSize$
with zero initial data.

\emph{Step 2. Homogeneous data.} Let $(W_a,\Phi_a)$ be the clamped initial
lift without curvature from \eqref{engt:initial}, and let $o_a$ be the lift of Lemma~\ref{rw18:tinitial}. Their norms are bounded by
$C(\|w_0\|_s+\|r\kappa S o_0\|_s)$. The difference between the solution and the lifts has zero initial
data, and, with the signs of \eqref{engb:couple}, its four sources are
\[
 (g_{\rm r},\chi_{\rm r})
 =\left(2\nu nlT o_a,\frac{2\nu nl}{\kappa^4}W_a\right),\qquad
 (g_0,\chi_0)=\left(ilc\Phi_a,-\frac{2in}{\kappa^2}\Phi_a\right).
\]
For the first pair, the two coupling bounds in
Lemma~\ref{rw18:coupled} apply. For the second pair, by
$c=4n^2/\kappa^2$, $|\kappa'|/\kappa\le k$ and $\Phi_a(1)=0$, we have
\begin{align*}
 \frac{J(g_0)}{N\sqrt L}
 &\lesssim \frac{\sqrt L}{N}J(\Phi_a),\\
 \frac{\sqrt L}{N}\|\kappa^{5/2}D_k\chi_0\|_s
 &\lesssim \sqrt L\left\|\sqrt\kappa
 \left(|\Phi_a'|+[k+2|\kappa'|/\kappa]|\Phi_a|\right)\right\|_s
 \lesssim\sqrt L J(\Phi_a).
\end{align*}
To justify the causal inversion for these sources, first realize their sum as a velocity force by Step~4 of Lemma~\ref{rw18:rough}. Indeed, take
\begin{align*}
 g_1&=2\nu nl\,o_a',&
 g_2&=2\nu nl\big[(r^{-1}-2L^2r/\kappa^2)o_a'-k^2o_a\big]+g_0,\\
 \chi&=\chi_{\rm r}+\chi_0,&
 g_1'+g_2&=g_{\rm r}+g_0 .
\end{align*}
For fixed parameters, $\|g_0/k\|_s+L\|r\kappa\chi_0\|_s
\lesssim_{n,l}J(\Phi_a)$. Hence this force, extended by zero, belongs to $e^{-\gamma t}L_t^2\ForcingSpace_s$. Lemma~\ref{rw18:inversion} gives a causal solution with zero initial value. For the uniform bound we keep $g_0,\chi_0$ separate and apply \eqref{engb:spectralxy} on the Fourier line. Only spatial derivatives occur in the four sources, so extending them by zero introduces no initial impulse. Plancherel and the preceding inequalities then yield
\[
 \|e^{\gamma t}(\PoloidalSize^{\rm rem}+\ToroidalSize^{\rm rem})\|_{L_t^2}
 \lesssim \|M(e^{\gamma t}W_a,e^{\gamma t}\Phi_a)\|_{L_t^2}
                +\mathcal O_\gamma(o_a).
\]
This gives the $L_t^2$ estimate for the sum of the lifts and the correction.

\emph{Step 3. Identification with the velocity semigroup.}
For fixed parameters $V_0\in H^1_0(D)^3$. Indeed, $\Phi_0$ and $o_0$
belong to $H^2(D)$ with the angular factor restored. The reconstruction
of the horizontal poloidal component differs from
\[
 \frac1n\left(r^{-1}\partial_\theta\Phi_0\,e_r
                         -\partial_r\Phi_0\,e_\theta\right)
\]
by $L^2 r^2\Phi_0'e_\theta/(n\kappa^2)$, which is in $H^1$ since
$r e_\theta=(-x_2,x_1)$ and $r\Phi_0'=\PlanePoint\cdot\nabla_h\Phi_0$.
The other components follow directly from the same identities.
Compatibility gives the wall condition. In particular $V_0\in H_l$
and $V_0\in\ForcingSpace_s$ by the weighted embedding in
Lemma~\ref{rw17:physical}.

For the initial contribution, extend the lifts and their correction by zero to $t<0$.
The lifts have traces $w_0,o_0$ by Proposition~\ref{rw17:initial}
and the Dirichlet evolution, respectively. The correction solves the
forced problem on the whole line. Since the time derivatives in
\eqref{engb:couple} are $-\partial_t W$ and $\partial_t\Omega$, the
transformed equations for the sum have sources
\[
 (g,\chi)=(-w_0,o_0)
   =\big(-T\Phi[V_0],\Omega[V_0]\big).
\]
These are precisely the scalar sources of
$(z-G_l)^{-1}V_0$, since $nV_{\theta,0}+lrV_{z,0}=-\Phi_0'$ and
\[
 (\partial_r+r^{-1}-2rL^2/\kappa^2)(-\Phi_0')
                -irk^2V_{r,0}=-T\Phi_0 .
\]
We check uniqueness of the difference at almost every frequency.
With the angular factor restored, its three scalars $W,\Phi,\Omega$
are in $H^1(D)$ by the bounds above and Lemma~\ref{rw18:coupled}
for the resolvent with force $V_0\in\ForcingSpace_s$. The homogeneous
equations on the punctured disk give successively
\[
 S\Omega\in L^2,\qquad
 T\Omega=S\Omega-4L^2r\kappa^{-2}\Omega'\in L^2,\qquad
 TW\in L^2,\qquad T\Phi=W .
\]
Here $r\partial_r=\PlanePoint\cdot\nabla_h$, so $T$ and $S$ are
elliptic operators with smooth coefficients on the disk. The identities
extend across the origin because their defects are in $H^{-1}(D)$
and supported at one point. The Dirichlet traces are zero for $\Phi$
and $\Omega$ and a single Fourier harmonic for $W$. Elliptic regularity,
applied successively to $\Omega,W,\Phi$, now gives smoothness.
By the momentum reconstruction in Section~\ref{engrec:section}
and Lemma~\ref{rw18:real}, the difference vanishes. The impulse
inversion in Lemma~\ref{rw18:inversion} therefore identifies the
reconstructed solution with $\mathbf1_{t>0}e^{tG_l}V_0$.

\emph{Step 4. The estimate for $\mathcal O_\gamma$.} We split the toroidal solution into its initial part, the part with the ordinary
forcing $\chi+2\nu nlW/\kappa^4$, and the part with the zero-trace forcing
$-2in\Phi/\kappa^2$. By Lemmas~\ref{rw18:tordinary}--\ref{rw18:tstrong} and
$\kappa^{5/2}|D_k(\Phi/\kappa^2)|\lesssim\sqrt\kappa|D_k\Phi|$,
the three parts are bounded by ${\cal D}_\gamma$.
\end{proof}

\begin{lemma}[Time supremum of the wall-weighted vorticity]\label{rw18:rho}
Fix $s=1/2$, and let $\rho=\min(1,p(1-r))$. Under the assumptions of
Lemma~\ref{rw18:timexy},
\[
 \|e^{\gamma t}\rho W\|_{L^\infty_tL_s^2}\lesssim_s{\cal D}_\gamma .
\]
\end{lemma}
\begin{proof}
\emph{Step 1. The viscous and curvature terms.} The poloidal vorticity equation has the
rough source $g_1'+g_2$, the curvature term and the viscous
toroidal coupling. Let
$h=e^{\gamma t}W$, $v=e^{\gamma t}\Phi$, $a_0=r/\kappa^2$, $b_0=r^{-s}\kappa$, $b=b_0\rho$ and
$d\sigma_s=r^{1-2s}dr$. We take the inner product of the equation with
$r^{-2s}\kappa^2\rho^2h$ in the measure $r\,dr/\kappa^2$. Since $\rho(1)=0$, there is no wall term.
By $|(\log b_0)'|\le k$ and $|\rho'|\le p\le k$, we have
\begin{align*}
 -\Re(Th,b^2h)_{a_0}
 &=\int_0^1\bigl(|(bh)'|^2+k^2|bh|^2-|b'h|^2\bigr)a_0dr\\
 &\ge c\|D_k(\rho h)\|_s^2-C\|kh\|_s^2 .
\end{align*}
For the curvature term, let $q=r^{-2s}\rho^2$. By $h=Tv$, we have
\begin{align*}
 \int_0^1 a_0 q v\,\overline{Tv}\,dr
 &=-\int_0^1 a_0 q (|v'|^2+k^2|v|^2)dr
   -\int_0^1a_0 q'v\overline{v'}dr,\\
 \left|\Re\!\int_0^1 ilc\,v\rho^2\bar h\,d\sigma_s\right|
 &\le 4LN^2\int_0^1 a_0 |q'v v'|dr
 \lesssim_s L\|kv\|_s\|v'\|_s ,
\end{align*}
where we used $|q'|\le C_s r^{-2s}k$ and $N^2/\kappa^2\le1$.

\emph{Step 2. The rough forcing.} Let $A'+B$ be a rough source, and let $\chi_\varepsilon=0$ for
$r<\varepsilon$, $\chi_\varepsilon=1$ for $r>2\varepsilon$ and
$|\chi_\varepsilon'|\lesssim\varepsilon^{-1}$. We take the inner product of $A'$ with $\chi_\varepsilon\rho^2h$
in the measure $r^{1-2s}dr$. The wall term vanishes
by $\rho(1)=0$. On $I_\varepsilon=(\varepsilon,2\varepsilon)$, we have
$\varepsilon^{-1}\le2/r\le2k$, so that the cutoff error satisfies
\[
 |(A,\chi_\varepsilon'\rho^2h)_s|
 \lesssim\|A\|_{s,I_\varepsilon}\,\|kh\|_{s,I_\varepsilon}
 \longrightarrow0 .
\]
Letting $\varepsilon\downarrow0$ with $A\in L_s^2$ and $kh\in L_s^2$, we obtain
\begin{align*}
 (A'+B,\rho^2h)_s
 &=-(A,\rho(\rho h)')_s
   -(A,[\rho'+(1-2s)\rho/r]\rho h)_s
   +(B/k,k\rho^2h)_s,\\
 |(A'+B,\rho^2h)_s|
 &\lesssim_s\|(A,B/k)\|_s
       \bigl(\|D_k(\rho h)\|_s+\|kh\|_s\bigr) ,
\end{align*}
where the last line follows from $|\rho'|\le k$, $1/r\le k$ and $0\le\rho\le1$.

\emph{Step 3. Conclusion.} We apply this bound to the weighted rough force and to the divergence form of
$2\nu nl e^{\gamma t}T\Omega$ from Lemma~\ref{rw18:coupled},
and let $G_t$ be the sum of their rough norms.
By Young's inequality, we get
\[
 \frac{d}{dt}\|\rho h\|_s^2+c_s\nu\|D_k(\rho h)\|_s^2
 \lesssim_s \nu\|kh\|_s^2+\gamma\|h\|_s^2
       +L\|D_k v\|_s^2+\nu^{-1}G_t^2 .
\]
Since $\gamma\lesssim\sqrt{\nu L}$ and $\kappa\ge1$, the time integral of the first three
terms is at most $C\|e^{\gamma t}\PoloidalSize\|_{L^2_t}^2$. Integrating in time and using
Lemma~\ref{rw18:timexy} for this quantity and for
$\nu^{-1}\int G_t^2dt$, we obtain the estimate.
To justify the initial term for rough data, let $\mathcal V_s$ be
the Dirichlet form domain of Lemma~\ref{rw17:match}. For fixed
parameters, $\rho h\in L^2(0,T;\mathcal V_s)$ by the graph bound.
Testing the equation against $\rho\varphi$, with
$\varphi\in\mathcal V_s$, gives $\partial_t(\rho h)\in
L^2(0,T;\mathcal V_s')$ by Steps~1--2 and $|\rho'|\le k$.
Hence $\rho h\in C([0,T];L_s^2)$. Its zero extension has derivative
with point mass $\rho w_0\delta_0$ by Step~3 of
Lemma~\ref{rw18:timexy}, so the initial term is
$\|\rho w_0\|_s^2\le\|w_0\|_s^2$.
\end{proof}

\subsubsection{The wall weight and the two horizontal spins}
\begin{lemma}[Weighted elliptic estimate for $|n|\ge2$]\label{rw18:hardy}
For $N\ge2$, every regular potential with $\Phi(1)=0$ satisfies
\begin{equation}\label{engb:hardy}
                 \|kD_k\Phi\|_s\le C_s\|\rho T\Phi\|_s .
\end{equation}
\end{lemma}
\begin{proof}
We take the inner product of the elliptic equation with
$c_1^2\Phi$, where $c_1=r^{-s}\kappa k=r^{-s-1}\kappa^2$, in the measure $r\,dr/\kappa^2$.
Since $rc_1'/c_1=-(1+s)+2r\kappa'/\kappa=2\vartheta-1-s\in[-1-s,1-s]$ and $\kappa\ge N\ge2$, we have
$|rc_1'/c_1|/\kappa\le(1+s)/2<1$. Completing the square and using the
Cauchy--Schwarz inequality, we get
\[
 c_s\|kD_k\Phi\|_s^2\le
 \|\rho T\Phi\|_s\,\|k^2\Phi/\rho\|_s .
\]
On the set where $r<1/2$ or $\rho=1$, the second factor is bounded by
$2\|kD_k\Phi\|_s$. On the remaining wall annulus, we have $p\le k\le2p$ and
$k^2/\rho\le4p/(1-r)$. Let $F(t)=\Phi(1-t)$ and $a=1/2$.
Since $F(0)=0$, integrating by parts, we get
\[
 \int_0^a\frac{|F|^2}{t^2}\,dt
 =-\frac{|F(a)|^2}{a}
     +2\Re\int_0^a\frac{\overline F F'}{t}\,dt
 \le2\|F/t\|_{L^2(0,a)}\,\|F'\|_{L^2(0,a)} .
\]
Therefore, $\|F/t\|_{L^2(0,a)}\le2\|F'\|_{L^2(0,a)}$, and the wall contribution is bounded by $Cp\|\Phi'\|_{L^2(1/2,1)}
\lesssim\|kD_k\Phi\|_s$, uniformly in $p$. This proves \eqref{engb:hardy}.
\end{proof}

\begin{lemma}[Velocity recovery at $|n|=1$]\label{rw18:spin}
For every $N\ge1$ and every clamped $\Phi$ and Dirichlet $\Omega$, the
reconstructed velocity satisfies
\[
             \|V\|_{\VelocitySpace_s}\lesssim_s\|\rho W\|_s+L\|\kappa^2\Omega\|_s .
\]
For $N=1$, the estimate on $kD_k\Phi$ in \eqref{engb:hardy} fails.
\end{lemma}
\begin{proof}
\emph{Step 1. The failure of \eqref{engb:hardy} for $N=1$.} Let
$\Phi=r\eta(r)$, where $\eta$ is a smooth cutoff equal to one near zero and to zero
near the wall. Then $T\Phi=O(r)$ and $k\Phi'\sim1/r$ at the axis, so that $\|\rho T\Phi\|_s<\infty$ and $\|kD_k\Phi\|_s=\infty$.

\emph{Step 2. The bounds for $N=1$.} We use
$c_1=r^{-s}\kappa$ in the proof of Lemma~\ref{rw18:hardy}, for which $|c_1'/c_1|\le sk$.
By the same Hardy inequality at the wall, we have
$\|\Phi/\rho\|_s\lesssim p^{-1}\|D_k\Phi\|_s$, which gives
\[
 L\|D_k\Phi\|_s\lesssim\|\rho W\|_s .
\]
On $r<a_0=\min(1/2,L^{-1})$, let $B_1=\Phi'-\Phi/r$. Then
\[
 (r^2 B_1/\kappa^2)'=(r^2/\kappa^2)
                    [W+L^2(1+2/\kappa^2)\Phi] .
\]
Here $1\le\kappa^2\le2$ and $\rho\ge1/2$. The operator
$f\mapsto r^{-3}\int_0^r u^2|f(u)|\,du$ has norm at most
$\int_0^1t^{s+1}dt$ in this norm. By the regularity at the axis and $L\le k$, we obtain
\[
 \|B_1/r\|_{s,(0,a_0)}\lesssim\|W\|_{s,(0,a_0)}
 +L^2\|\Phi\|_s\lesssim\|\rho W\|_s .
\]

\emph{Step 3. The velocity.} The reconstructed velocity is
\[
 (V_r,V_\theta,V_z)=(i\Phi/r,-n\Phi'/\kappa^2+lr\Omega,-lr\Phi'/\kappa^2-n\Omega).
\]

For $N\ge2$, we use Lemma~\ref{rw18:hardy}. For $n=\pm1$, by $V_1\pm iV_2=e^{\pm i\theta}(V_r\pm iV_\theta)$, the
poloidal horizontal components in the two Cartesian spins are
\[
 V^p_1\pm iV^p_2
 =i e^{i(n\pm1)\theta}\bigl(\Phi/r\mp n\Phi'/\kappa^2\bigr).
\]
At $n=1$, the plus sign gives the index $2$, and at $n=-1$, the minus sign
gives the index $-2$. In both cases, the coefficient is
\[
 \frac\Phi r-\frac{\Phi'}{\kappa^2}
 =-B_1+\frac{L^2r^2}{\kappa^2}\Phi',
\]
where we used $\kappa^2-1=L^2r^2$. Therefore, it is bounded by
$|B_1|+L^2r^2|\Phi'|$ on $(0,a_0)$. The other spin has the index
zero and is annihilated by $\partial_\theta^2$. For $r>a_0$, we have
$r^{-1}\lesssim_{\ell_0}L$, and the remaining poloidal terms are bounded by
$CL\|D_k\Phi\|_s$.

The toroidal components are bounded by $C L\|\kappa^2\Omega\|_s$,
since their horizontal multipliers acting on $lr\Omega$ are $O(L^2r+L+(N+1)^2/r)$,
and the axial multiplier acting on $n\Omega$ is $O(L(1+Lr+N))$. This completes the proof of the lemma.
\end{proof}

\begin{proposition}[Flat evolution at low axial frequencies]\label{rw18:flat}
Fix $s=1/2$. Let $N\ge1$, $L\ge\ell_0$, $\nu L^2\le2$ and
$0\le\gamma\le c_s\sqrt{\nu L}$. Then the causal velocity with
compatible physical data and ordinary forcing satisfies
\begin{equation}\label{engb:flat}
 \begin{aligned}
 &\|e^{\gamma t}V\|_{L_t^\infty \VelocitySpace_s}
    +\sqrt\nu\|e^{\gamma t}\nabla_l V\|_{L_t^2\VelocitySpace_s}\\
 &\quad+\nu^{5/6}L^{2/3}\|e^{\gamma t}\nabla_l^2V\|_{L_t^2\ForcingSpace_s}
      +L\|e^{\gamma t}\kappa\Phi\|_{L_t^2L_s^2}
 \lesssim_s{\cal D}_\gamma .
 \end{aligned}
\end{equation}
\end{proposition}
\begin{proof}
By Lemmas~\ref{rw18:timexy}--\ref{rw18:spin}, we have the bound for the supremum in time.
For the two space-time
derivative terms, we use \eqref{engtrrec:tan} and \eqref{engtrrec:hess}, where the
terms with fewer derivatives in the Hessian estimate are bounded by
$\nu^{5/6}L^{2/3}\lesssim\sqrt\nu$.
For the last term, we use $L\kappa\le\sqrt{L\kappa}\,k$.
\end{proof}
We sum the squares of the modal estimates, using Lemma~\ref{rw17:physical}
for the initial norms and the angular orthogonality for the forcing. For
the supremum in time, we use
\[
 \sup_{t\ge0}\sum_n\|v_n(t)\|^2\le\sum_n\sup_{t\ge0}\|v_n(t)\|^2 .
\]
For the two time weights in the nonlinear estimate, we take $b_0=c\sqrt\nu$ such that $2b_0\le c_s\sqrt{\nu\ell_0}$,
use $\gamma=2b_0$ in \eqref{engb:flat}, and decrease the weight in
the supremum. Restricting a causal solution, after its
force has been extended by zero, gives the same constant on every finite time interval.
Section~\ref{eng:evolution} uses the estimate for the frozen operator,
\eqref{engfr:frozen}, and the bound on its time increments to pass from this
flat evolution to the problem with coordinate-dependent coefficients.

\subsection{Exclusion of right half-plane spectrum by varying the axial frequency}
\label{engca:sec}

We now justify the contour shift used for the physical velocity in
Lemma~\ref{rw18:timexy}. We first prove that the estimates on the
left boundary line hold along a continuous interval of axial frequencies.

\begin{lemma}[Boundary-line uniqueness at real axial frequencies]\label{rw18:real}
Fix $L_0\ge\ell_0$ and $0\le\gamma<1$ with
$\gamma\le\epsilon_1\sqrt{\nu L_0}$, where $\epsilon_1$ is the
constant in the uniform spectral strip of Part~I.
For every real $L\ge L_0$ with $\nu L^2\le2$, and for
either sign $l=\pm L$, the no-slip modal pencil has trivial kernel on
$\Re z=-\gamma$ in every angular sector.
\end{lemma}
\begin{proof}
For $z=il(\lambda-1)$ on the boundary line we have
\[
 |l\Im\lambda|=\gamma\le\epsilon_1\sqrt{\nu L_0}
 \le\epsilon_1\sqrt{\nu |l|}.
\]
For $n=0$, Corollary~\ref{rw14:noslip} with zero force gives zero meridional vorticity, and Lemma~\ref{rw14:swirlzero} gives zero swirl. The Dirichlet inverse then gives zero meridional velocity. These two estimates involve no axial lattice restriction. For $n\ne0$ we use the regional estimates at $s=1/2$ for real $l$ with $|l|\ge L_0$. All of them except the following two
compactness arguments use only the magnitude and the sign of $l$.

\emph{Step 1. The curvature at bounded frequencies.} In this compactness argument, the integer
$n$ can still be held fixed, while a limit $l_j\to l_\infty$ exists
because $L_0\le |l_j|\le C$. On every compact subinterval of $0<r<1$,
the coefficients of $T_{n,l_j}$ and of its formal adjoint, together with all their
radial derivatives, converge uniformly to those for $l_\infty$.
The common bound for the weighted $r^{-1}$ norm controls the discarded
mass near the axis uniformly, and the zero trace passes to the limit by weak convergence
near the wall. Taking smooth compactly supported test functions, we obtain
the same limiting Dirichlet equation with $T_{n,l_\infty}$, and
its positive-function inequality holds for every such real $l_\infty$.
This gives the compactness step for a real parameter.

\emph{Step 2. The endpoint argument for the transition region.} In Section~\ref{engvp:section} of Part~I,
we fix one of the finitely many bounded angular orders and allow $L$ to vary in
$[L_0,P_s]$. All Dirichlet energy norms are then equivalent on the same
space. In the natural measure $r\,dr/\kappa^2$, both the elliptic form
and the multiplier $c(L)/(1-r^2)$ vary continuously in operator norm;
for the latter, the difference acts from $L_s^2$ to the dual of the energy space with
norm $O(|L-L'|)$, by the Hardy inequality at the wall. The positive-function
identity excludes a kernel at every real $L$ in the interval, so that the continuity
of inversion and compactness give uniform endpoint inverses on both spaces.
The comparison of order $O(d)$ in \eqref{engvp:enddiff} is already uniform there.

Therefore, the periodic Fourier lattice can be imposed after the continuation.
\end{proof}

We write $D$ for the unit disk, $U=1-|\PlanePoint|^2$ and $l=\sigma L$ with
$\sigma=\pm1$. Let $V_l=\{v\in H^1_0(D)^3:
\operatorname{div}_h v_h+ilv_3=0\}$ and $H_l=\overline{V_l}^{L^2}$,
let $\mathbb P_l$ be the orthogonal projection onto $H_l$, and let $G_l$ be the flat projected generator.

\begin{lemma}[Spectral box and continuous solenoidal spaces]\label{rw18:box}
Every eigenvalue of $G_l$ at a nonzero real frequency satisfies
\begin{equation}\label{engca:box}
 \Re z\le1-\nu L^2,\qquad |\Im z|\le L+1.
\end{equation}

For $l=\sigma L$ with $L$ in a compact subinterval of $(0,\infty)$, the maps
$T_l=\operatorname{diag}(1,1,l_r/l)$, based at a fixed $l_r$, identify
the solenoidal spaces, and the family $T_l^{-1}(2-G_l)^{-1}T_l$ consists of compact operators on $H_{l_r}$ and is continuous in operator norm.
\end{lemma}
\begin{proof}
\emph{Step 1. The spectral box.} Let $G_lv=zv$ with $\|v\|_2=1$, and write $z=il(\lambda-1)$, so that
\[
 il(\lambda-r^2)v-2(\PlanePoint\cdot v_h)e_3-\nu\Delta_lv+\nabla_lp=0 .
\]
Let $d=\|\nabla_l v\|_2^2$ and $m=\|rv\|_2^2$.
Taking the $L^2$ inner product with $v$, we get
\begin{align*}
 \nu d-l\Im\lambda+il(\Re\lambda-m)
 &=2\int_D rv_r\overline{v_3}\,d\PlanePoint,\\
 \left|2\int_D rv_r\overline{v_3}\,d\PlanePoint\right|
 &\le\int_D r|v|^2\,d\PlanePoint\le \sqrt m ,
\end{align*}
where we used $2|v_rv_3|\le|v|^2$ and the Cauchy--Schwarz inequality. Completing the square in $\Re\lambda$, we also have
\begin{align*}
 (\nu d-l\Im\lambda)^2+l^2(m-\Re\lambda)^2&\le m,\\
 (\nu d-l\Im\lambda)^2+
 l^2\left(m-\Re\lambda-\frac{1}{2l^2}\right)^2
 &\le\Re\lambda+\frac1{4l^2}.
\end{align*}
Since $0\le m\le1$, $d\ge L^2$, $\Re z=-l\Im\lambda$ and $\Im z=l(\Re\lambda-m)-l(1-m)$, taking the real and imaginary
parts of the first identity, we obtain
\[
 \Re z\le\sqrt m-\nu d\le1-\nu L^2,\qquad
 |\Im z|\le L(1-m)+\sqrt m\le L+1 .
\]
This proves \eqref{engca:box}.

\emph{Step 2. Continuity in $l$.} The map $T_l$ identifies $V_{l_r}$ and $H_{l_r}$
with $V_l$ and $H_l$, respectively, and preserves the Dirichlet boundary condition. On the
reference spaces, let $m_l(u,v)=(T_lu,T_lv)$, and let $a_l$ be the
pulled-back weak form of $-G_l$. Its coefficients vary continuously
in $\mathcal L(V_{l_r},V_{l_r}')$. Since
\[
 \Re(2m_l+a_l)(v,v)\ge
 \nu\|\nabla_hT_lv\|_2^2+(1+\nu L^2)m_l(v,v),
\]
the inverse of the form operator $B_l=2m_l+a_l$ is
bounded from $V_{l_r}'$ to $V_{l_r}$, uniformly on the compact interval.
Let $M_l:H_{l_r}\to V_{l_r}'$ be the mass map and
$i:V_{l_r}\hookrightarrow H_{l_r}$ the compact inclusion. Then
\begin{align*}
 K_l:=T_l^{-1}(2-G_l)^{-1}T_l&=i B_l^{-1}M_l,\\
 K_l-K_j&=iB_l^{-1}(M_l-M_j)
       +iB_l^{-1}(B_j-B_l)B_j^{-1}M_j .
\end{align*}
Both form differences converge to zero in operator norm as $j\to l$.
Since $i$ is compact, $K_l$ is compact, and the second identity gives the
continuity in operator norm.
\end{proof}

\begin{proposition}[Half-plane exclusion for the velocity]\label{rw18:physicalplane}
Under the boundary-line uniqueness of Lemma~\ref{rw18:real},
\begin{equation}\label{engca:exclusion}
 \{z:\Re z\ge-\gamma\}\subset\rho(G_l),\qquad |l|\ge L_0.
\end{equation}
\end{proposition}
\begin{proof}
By \eqref{engca:box}, if $L\ge L_*=\sqrt{2/\nu}$, then $\Re z\le1-\nu L^2\le-1$.
For $L_0\le L<L_*$, we vary $l$ continuously from $\sigma L_*$ to
$\sigma L$ and use the fixed rectangle $\mathcal R$ given by
\[
 -\gamma\le\Re z\le 2,\qquad |\Im z|\le L_*+2.
\]
By Lemma~\ref{rw18:real} with the regional weight $s=1/2$, there are no kernel vectors on its left edge. Indeed, the angular
projections of a nonzero kernel vector give a nonzero modal kernel
vector, since simultaneous rotations of $\PlanePoint$ and of the horizontal
components preserve the weak problem. By \eqref{engca:box}, there are no
eigenvalues on the remaining edges.

For $\zeta\in\partial\mathcal R$, we factor the resolvent on the fixed
space $H_{l_r}$:
\[
 T_l^{-1}(\zeta-G_l)^{-1}T_l
 =K_l[I+(\zeta-2)K_l]^{-1},\qquad
 K_l=T_l^{-1}(2-G_l)^{-1}T_l .
\]
The bracket is the identity plus a compact operator. If $w\ne0$ belonged to its kernel, then by $(2-G_l)T_lK_lw=T_lw=(2-\zeta)T_lK_lw$, the vector $T_lK_lw\ne0$ would be an eigenvector of $G_l$ with the eigenvalue $\zeta$, which is a contradiction. By the Fredholm alternative and Lemma~\ref{rw18:box}, the resolvent is jointly continuous in operator norm
in $l$ and $\zeta$ along the contour. Therefore, the Riesz projection
\[
 P_L=\frac{1}{2\pi i}\int_{\partial{\cal R}}
         T_l^{-1}(\zeta-G_l)^{-1}T_l\,d\zeta
\]
varies continuously in operator norm. If $\|P_L-P_{L'}\|<1$, then
$P_{L'}$ is injective on $\operatorname{ran}P_L$, since
$P_{L'}v=0$ and $v=P_Lv$ imply
$\|v\|=\|(P_L-P_{L'})v\|\le\|P_L-P_{L'}\|\|v\|$. Interchanging the two projections, we obtain the
equality of their finite ranks. Thus, the rank is locally constant, and therefore
constant on the interval. At $L=L_*$, it vanishes by
\eqref{engca:box}, so that the rectangle contains no eigenvalue for any
$L$ in the interval. By \eqref{engca:box} and the compactness of the resolvent, we obtain \eqref{engca:exclusion}.
\end{proof}

\begin{lemma}[Causal inversion for ordinary forcing]\label{rw18:inversion}
Under the assumptions of Proposition~\ref{rw18:physicalplane}, the inverse
Fourier transform on $\Re z=-\gamma$ gives the causal
solution with zero initial value for a force supported in $t\ge0$. The coupled graph bound at $s=1/2$ extends this inverse, by density, to the corresponding weighted forcing norm.
\end{lemma}
\begin{proof}
\emph{Step 1. The contour shift.} Let $F$ be smooth in space and time and compactly supported in positive time. The force need not be solenoidal. Set
\[
 v(t)=\int_0^t e^{(t-u)G_l}\mathbb P_lF(u)\,du\quad (t\ge0),\qquad
 v(t)=0\quad(t<0)
\]
be the causal solution. By the flat energy inequality, we have
$\|e^{tG_l}\|\le e^{(1-\nu L^2)t}$, so that the Laplace transform of $v$ exists on
$\Re z=2$. Integrating by parts in $\partial_t v-G_lv=\mathbb P_l F$, we get
$(z-G_l)\widetilde v(z)=\mathbb P_l\widetilde F(z)$ on that line. We move
the line to $\Re z=-\gamma$. By Proposition~\ref{rw18:physicalplane}, there are
no poles in the intervening strip. For the integrals over the horizontal
edges, let $v_z=(\sigma+iy-G_l)^{-1}f$. Taking the imaginary part of the inner product of the
flat momentum equation with $v_z$ and using $0\le1-r^2\le1$ and $2|(v_z)_r(v_z)_3|\le|v_z|^2$, we get
\[
 |y|\|v_z\|_2^2\le
 L\|v_z\|_2^2+2\int_D r|(v_z)_r(v_z)_3|\,d\PlanePoint+
          \|f\|_2\|v_z\|_2
 \le(L+1)\|v_z\|_2^2+\|f\|_2\|v_z\|_2.
\]
Therefore, $\|v_z\|_2\le\|f\|_2/(|y|-L-1)$ for $|y|>L+1$,
uniformly in $-\gamma\le \sigma\le2$.
Let $\widetilde F(z)=\int_0^\infty e^{-zt}F(t)dt$.
For every integer $m\ge1$, integrating by parts, we have
\[
 z^m\widetilde F(z)=\int_0^\infty e^{-zt}F^{(m)}(t)dt,\qquad
 \sup_{-\gamma\le \sigma\le2}\|\widetilde F(\sigma\pm iR)\|
 \le C_{F,m,\gamma}R^{-m}.
\]
Let $K(z)=(z-G_l)^{-1}\mathbb P_l\widetilde F(z)$. For fixed $t$, the two horizontal
integrals on the rectangle satisfy
\[
 \int_{-\gamma}^2\|e^{(\sigma\pm iR)t}K(\sigma\pm iR)\|d\sigma
 \le\frac{(2+\gamma)\max(e^{-\gamma t},e^{2t})C_{F,m,\gamma}}
              {(R-L-1)R^m}\longrightarrow0.
\]
Thus, both vertical integrals have the same limit. The inverse transform on
$\sigma=2$ vanishes for $t<0$, and so does the inverse transform on $\sigma=-\gamma$.

\emph{Step 2. The graph estimates.} Let
$R_l(z)=(z-G_l)^{-1}\mathbb P_l$ on smooth data, and let $B$ be any one of the linear spatial
operators in the graph estimate, with the uniform bound $M$ on
the line from the forcing space $\ForcingSpace$ to a space
$Z$. For smooth causal data, we have
\begin{align*}
 \mathcal F_t(e^{\gamma t}Bv)(\omega)
  &=B R_l(-\gamma+i\omega)\mathcal F_t(e^{\gamma t}F)(\omega),\\
 \|e^{\gamma t}Bv\|_{L_t^2Z}^2
  &=\frac1{2\pi}\int_{\mathbb R}
       \|B R_l(-\gamma+i\omega)\widetilde F(-\gamma+i\omega)\|_Z^2d\omega
  \le M^2\|e^{\gamma t}F\|_{L_t^2\ForcingSpace}^2 .
\end{align*}
The bound is for $BR_l(z)$ acting on $F$ itself. No boundedness of $\mathbb P_l$ on $\ForcingSpace$ is required. Approximating the unprojected $F$ in the weighted forcing norm gives a Cauchy sequence in the norm of each $Bv$. For fixed parameters the convergence also holds in $C([0,T];H_l)$ on each finite interval. Indeed, $\ForcingSpace_l\hookrightarrow V_l'$ since
\[
 |(F,\varphi)|\lesssim \|F\|_{\ForcingSpace_l}
 \big(\|\varphi_h\|_2+L^{-1}\|r^{-1/2}\|_{L^3(D)}
                       \|\varphi_3\|_{L^6(D)}\big) .
\]
Testing the equation for a difference $d$ with $d$ gives
\[
 \frac{d}{dt}\|d\|_2^2+\nu\|\nabla_l d\|_2^2
 \le 2\|d\|_2^2+C_{\nu,l}\|F_j-F_k\|_{\ForcingSpace_l}^2 .
\]
Thus the limit has zero initial trace and vanishes for negative times. If the force
is supported in $[t_0,t_0+h]$, by translation, we obtain the
estimate for the full tail:
\[
 \|e^{\gamma(t-t_0)}Bv\|_{L^2(t>t_0;Z)}
 \le M e^{\gamma h}\|F\|_{L^2(t_0,t_0+h;\ForcingSpace)} .
\]
For an initial impulse $v_0\delta_0$, pair the inversion integral with a compactly supported smooth test function $\varphi(t)$. Then
$\int e^{zt}\varphi(t)\,dt=O_{\varphi,m,\gamma}((1+|\Im z|)^{-m})$ uniformly on the strip. The same shift identifies the inverse in distributions with $\mathbf1_{t>0}e^{tG_l}v_0$ for $v_0\in H_l$.
\end{proof}

The impulse inversion only identifies the solution. For $n\ne0$ the
uniform estimates for initial data follow from the two scalar lifts
and their correction in Lemma~\ref{rw18:timexy}.

\section[Pressure and frozen coefficients]{Pressure, angular summation and variation of the frozen operator}
\label{evol:pressure}

We fix an axial frequency $l\ne0$, let $L=|l|\ge\ell_0$, and write
$w=r^{-s}$, $\Omega=\partial_\theta$, $\nabla_l=(D_{\PlanePoint},il)$ and
$\Delta_l=\Delta_{\PlanePoint}-L^2$. The measure on the disk is $d\PlanePoint=r\,dr\,d\theta$.
For the estimates of the disk pressure and of the multiplication operators, we take $1/2\le s<1$, while
we use the regional resolvent estimates of Part~I and the resulting frozen
estimate only at $s=1/2$, the exponent used in the nonlinear argument.
For a single mode, the Cartesian norms with $w=r^{-s}$ are
\begin{align*}
 \|u\|_Z&=\|w(1,Lr,\Omega)u\|_2,\\
 \|F\|_{\ForcingSpace_{s,l}}^2
 &=\|F_h\|_Z^2+L^2\|rwF_3\|_2^2,\\
 \|v\|_{\VelocitySpace_{s,l}}^2
 &=\|w(rL^2,L,r^{-1}\Omega^2)v_h\|_2^2+L^2\|v_3\|_Z^2 .
\end{align*}
With $l$ fixed we suppress the index $l$, and write
$\ForcingSpace=\ForcingSpace_{s,l}$ and $\VelocitySpace=\VelocitySpace_{s,l}$
when $s$ is clear. In particular $\ForcingSpace_l=\ForcingSpace_{1/2,l}$
and $\VelocitySpace_l=\VelocitySpace_{1/2,l}$.
For tensors, the distinction between horizontal and axial components refers
to the velocity index. In particular, $G$ contracts the derivative indices in $G:D_{\PlanePoint}^2v$ separately for each velocity component.
All constants below may depend on the fixed period and on the cutoff parameters.

\subsection{Multiplication by the moving-coordinate coefficients}
Let $\CoordinateMap(\PlanePoint)=\PlanePoint-\eta(\PlanePoint)$, $A=(D_{\PlanePoint}\CoordinateMap)^{-1}$, $J=\det A$, $G=AA^{\mathsf T}$
and $H=(aJ)^{-1}\operatorname{diag}(G,1)$. At $s=1/2$ the bound
$e_T\le e\ll1$ in \eqref{seriesII:coef-size} gives the following
inequalities. For $1/2<s<1$ we assume them separately with $w=r^{-s}$:
\[
 \|\eta\|_2+\|(1,w\Omega)D_{\PlanePoint}^3\eta\|_2+|a-1|\lesssim e,\qquad
 \|(1,w\Omega)D_{\PlanePoint}\eta_t\|_2+|a_t|\lesssim \nu e .
\]
Here time is measured in the moving coordinates.

\begin{lemma}[Angular control of a disk gradient]\label{rw15:grad}
For every scalar $b$ on $D$, the Cartesian gradient $g=D_{\PlanePoint}b$ satisfies
\begin{equation}\label{engfr:gradient}
 \|wg\|_2\le C_s(\|g\|_2+\|w\Omega g\|_2).
\end{equation}
\end{lemma}
\begin{proof}
\emph{Step 1. The angular mean.} Let $\bar g$ be the angular mean of $g$, and let
$m=\overline{e_\theta(e_\theta\cdot g)}$. By
$re_\theta\cdot g=\partial_\theta b$ and
$\partial_\theta e_\theta=-e_r$, integrating by parts in $\theta$, we get $rm=\overline{e_\theta\,\partial_\theta b}=\overline{e_r b}$. Differentiating in $r$ and using $\partial_rb=e_r\cdot g$ and $e_re_r^{\mathsf T}+e_\theta e_\theta^{\mathsf T}=I$, we obtain
\begin{align*}
 m+rm'&=\overline{e_r(e_r\cdot g)}=\bar g-m,\\
 rm'&=\overline{(I-2e_\theta e_\theta^{\mathsf T})(g-\bar g)},&
 |rm'|&\lesssim\|g-\bar g\|_{L^2_\theta}
            \lesssim\|\Omega g\|_{L^2_\theta}.
\end{align*}
Here the second line follows from $rm'=\bar g-2m=\overline{(I-2e_\theta e_\theta^{\mathsf T})g}$, $\overline{e_\theta e_\theta^{\mathsf T}}=I/2$
and the angular Poincar\'e inequality.

\emph{Step 2. Radial integration.} We choose $r_0\in[1/2,1]$
with $|m(r_0)|\lesssim\|g\|_2$. Let $Hf(r)=\int_r^{r_0}f(t)\,dt/t$, so that $m=m(r_0)-H(rm')$ on $(0,r_0)$,
and let $\LogRadius=\log(r_0/r)$. Then
\[
 e^{-(1-s)\LogRadius}Hf(r_0e^{-\LogRadius})
 =\int_0^{\LogRadius} e^{-(1-s)(\LogRadius-\xi)}e^{-(1-s)\xi}f(r_0e^{-\xi})\,d\xi .
\]
The kernel has $L^1$ norm $(1-s)^{-1}$, and
$r^{1-2s}|dr|=r_0^{2-2s}e^{-2(1-s)\LogRadius}\,d\LogRadius$.
By Young's inequality, the weighted norm of $m$ on $(0,r_0)$
is bounded by $C_s(\|g\|_2+\|w\Omega g\|_2)$. By
$\bar g=2m+rm'$ and the angular Poincar\'e inequality for
$g-\bar g$, we obtain \eqref{engfr:gradient} on $(0,r_0)$. On $[r_0,1]$, the weight is bounded. This completes the proof of the lemma.
\end{proof}

The inequality fails without the gradient structure. For example, a radial scalar
$g_\varepsilon=\psi(r/\varepsilon)$ supported in
$\varepsilon<r<2\varepsilon$ satisfies $\Omega g_\varepsilon=0$ and
$\|wg_\varepsilon\|_2/\|g_\varepsilon\|_2\asymp\varepsilon^{-s}$.

\begin{lemma}[Spatial and temporal bounds for the coordinate coefficients]\label{rw15:coords}
Let $C$ be one of $G/a-I$, $a^{-1}-1$ and $H-I$, and let $\mathcal H=H^1(\mathbb T)$.
Under the above bounds on the coordinate energy, each component of $C$ satisfies
\begin{align}
 &\|wD_{\PlanePoint}^2 C\|_{L^2(rdr;\mathcal H)}
 +\|D_{\PlanePoint} C\|_{L^\infty_r\mathcal H}
 +\|C\|_{L^\infty_r H^2_\theta}\nonumber\\[-2pt]
 &\qquad
 +\|C\|_{H^2(dr;\mathcal H)}
 +\|C\|_{H^2(D)}+\|\Omega C\|_{H^2(D)}\le C_s e ,
 \label{engfr:static}\\
 &\|C(t)-C(u)\|_{L^2(r^{1-2s}dr;\mathcal H)}
       \le C_s e\nu |t-u| .\label{engfr:time}
\end{align}
\end{lemma}
\begin{proof}
Applying Lemma~\ref{rw15:grad} to the gradients $D_{\PlanePoint}\partial_{ij}\eta_k$
and $D_{\PlanePoint}\partial_t\eta_k$, with both Cartesian components of each
gradient, we get
\[
 \|wD_{\PlanePoint}^3\eta\|_2\lesssim e,\qquad \|wD_{\PlanePoint}\eta_t\|_2\lesssim\nu e .
\]
Write $D=D_{\PlanePoint}$ in derivative expressions. For $f=D^2\eta$
and then $f=D\eta$, average the identity
$f(r)=f(b)+\int_b^r e_r\cdot Df(y)\,dy$ over $1/2<b<1$,
where $e_r=(\cos\theta,\sin\theta)$. This gives
\[
 \sup_r\|f(r)\|_{\mathcal H}
 \lesssim \|f\|_{H^1(1/2<r<1)}
  +\Big(\int_0^1r^{2s-1}\,dr\Big)^{1/2}
            \|w D f\|_{L^2(rdr;\mathcal H)} .
\]
The first term is bounded by $C(\|\eta\|_2+\|D^3\eta\|_2)$.
In the second application use $w\in L^2(D)$ and the first bound on
$D^2\eta$. Thus $\|(D\eta,D^2\eta)\|_{L^\infty_r\mathcal H}\lesssim_s e$.
Each entry of $C$ is a smooth function $c(D\eta,a)$ with $c(0,1)=0$.
Since $\mathcal H$ is an algebra,
\[
 \|D^2C(r)\|_{\mathcal H}
 \lesssim\|D^3\eta(r)\|_{\mathcal H}+\|D^2\eta(r)\|_{\mathcal H}^2,
 \qquad \|\Omega C(r)\|_{\mathcal H}\lesssim r\|DC(r)\|_{\mathcal H}.
\]
Now $[D^2,\Omega]C$ is a constant linear combination of second
derivatives of $C$, and $\partial_r^2C=(e_r\otimes e_r):D^2C$.
Integrating with $r^{1-2s}\ge1$ gives \eqref{engfr:static}.

The time derivative of $C$ is linear in $D_{\PlanePoint}\eta_t$ and $a_t$, with coefficients
bounded in $L^\infty_r\mathcal H$. Integrating it from $u$ to $t$, we obtain \eqref{engfr:time}.
For the time-continuous representative in $L^2(r^{1-2s}dr;\mathcal H)$,
\eqref{engfr:static} holds at every time by weak lower semicontinuity
along a sequence of times at which the bounds hold.
\end{proof}

\begin{lemma}[Coefficient multiplication after angular summation]\label{rw15:mult}
Suppose that the coefficient of Lemma~\ref{rw15:coords} multiplies a
Cartesian vector $v$. If $E=Z$, or if $E=\ForcingSpace$ and the coefficient preserves the
horizontal and the axial components, then
\begin{equation}\label{engfr:mult}
 \mathcal B_E(Cv)\le C_s e\,\mathcal B_E(v),\qquad E=Z,\ForcingSpace .
\end{equation}
For a matrix with the same coefficient bounds, the estimate from
$Z$ to $\ForcingSpace$ holds without the block condition.
\end{lemma}
\begin{proof}
Both $H$ and the principal viscous perturbations have the
required block structure. This structure is needed for $E=\ForcingSpace$, whose weights depend on the velocity component. For example, a constant matrix carrying $F_3$
to $F_1$ does not satisfy the estimate for data supported near
$r=0$, since $\|rwF_3\|_2$ does not control $\|wF_1\|_2$ there.

\emph{Step 1. The wall annulus.} Use the rough norms of
Section~\ref{engfr:section}, with the same radial cutoff $\chi$ for
all angular orders. Write $t_0=\nu/L$ and $\delta=t_0^{1/3}$.
In III and V let $R^2=\Re\lambda$, and in V let $d=1-R^2$.
On $I=(1/2,1)$ let $n=n'+j$,
$p_n=(n^2+L^2)^{1/2}$ and $q_n=p_n$ in II and III,
$q_n=p_n+d^{-1}$ in V. By $L\ge\ell_0$,
$q_n/q_{n'}\le1+|j|/q_{n'}\lesssim_{\ell_0}\langle j\rangle$.
Before truncation at one, $\rho_n$ is a positive combination of
$q_n^{1/4}$ and $q_n^{3/4}$ in III and V, and is proportional to
$q_n^{(1-s)/2}$ in II. Hence
\[
 \frac{\rho_n}{\rho_{n'}}\lesssim_{\ell_0}\langle j\rangle^{3/4},
 \qquad
 \frac{1+|n|+Lr}{1+|n'|+Lr}\le1+|j| .
\]
The one-dimensional trace estimate
$\sup_I |C_j|^2\lesssim\|C_j\|_{L^2(I)}^2+
\|C_j\|_{L^2(I)}\|C_j'\|_{L^2(I)}$
and \eqref{engfr:static} give, with all radial norms restricted to $I$,
\[
 \sum_j\langle j\rangle^5\sup_I|C_j|^2
 \lesssim \|C\|_{L^2_rH^3_\theta}\|\partial_r C\|_{L^2_rH^2_\theta}
                 +\|C\|_{L^2_rH^3_\theta}^2\lesssim e^2 .
\]
Let $c_j=\sup_I|C_j|$. Applying the two ratio bounds to the Fourier
series of $C(1-\chi)v$, we use
\begin{align*}
 \sum_j\langle j\rangle^{7/4}c_j
 &\le\Big(\sum_j\langle j\rangle^{-3/2}\Big)^{1/2}
       \Big(\sum_j\langle j\rangle^5 c_j^2\Big)^{1/2}\lesssim e,\\
 \bigg\|\sum_{n'}\langle n-n'\rangle^{7/4}c_{n-n'}u_{n'}\bigg\|_{\ell_n^2}
 &\lesssim e\|u\|_{\ell^2}.
\end{align*}
Away from this annulus the wall weights equal one, and the bound
follows from the product rule in $\theta$ on $(1-\chi)v$.

\emph{Step 2. The critical annulus.} We use $y=r^2/R^2-1$ in Region III and the
\emph{unscaled} variable $y=r^2-R^2$ in Region V. We set
$P_{n'}=Q_{n'}=(1+n'^2+L^2R^2)^{1/2}$ in III, and
$P_{n'}=1+|n'|+L$ and $Q_{n'}=p_{n'}+d^{-1}$ in V.
In these coordinates the symbols are
\[
 m_n(\eta)=\frac{Q_n}{(Q_n^2+c(\eta)^2)^{1/2}},\qquad
 c(\eta)=\min\{B,(\operatorname{sgn}(l)\eta)_+\},\qquad
 B=\begin{cases}(R^4/t_0)^{1/3}&\text{in III},\\
                 \delta^{-1}&\text{in V}.\end{cases}
\]
Indeed, in V take the equivalent cap $d/\delta$ in the scaled
variable $Y=y/d$ of Section~\ref{engfr:section}. For $g_*(Y)=g(dY)$
the scaled symbol $m_{*,n}$ with parameter $dQ_n$ satisfies
\[
 \widehat g_*(\zeta)=d^{-1}\widehat g(\zeta/d),\qquad
 m_{*,n}(d\eta)=m_n(\eta),\qquad
 \sqrt d\,\|m_{*,n}\widehat g_*\|_2=\|m_n\widehat g\|_2 .
\]
We extend the coefficient to a slightly larger annulus, and in III we may cut it off on a fixed $y$-interval. The change of the area measure gives a factor $R^{-1}$ in $L^2$, while each Cartesian derivative produced by differentiation
in $y$ and $\theta$ carries at least one factor $R$ on this annulus.
For $C$ and $\Omega C$ without further derivatives, we use their supremum bounds.
In V, we extend the coefficient through the wall to a fixed exterior
annulus by a bounded $H_y^2$ extension commuting with angular derivatives.
We cut off the extension on a fixed $y$-interval independent of $d$.
Therefore, the full Fourier transform of the coefficient satisfies
\[
 \|\langle j\rangle(1+j^2+h^2)\widehat C_j(h)\|_{\ell^2_jL^2_h}
 \lesssim e .
\]
We extend the localized input $\chi v$ by zero.
Since $|c(\eta-h)-c(\eta)|\le|h|$, we obtain
\[
 \frac{m_n(\eta)}{m_{n'}(\eta-h)}
 \le \frac{Q_n}{Q_{n'}}\,
 \frac{(Q_{n'}^2+c(\eta)^2)^{1/2}+|h|}{(Q_n^2+c(\eta)^2)^{1/2}}
 \le \max(1,Q_n/Q_{n'})+|h|/Q_{n'} .
\]
On the patch, a smooth cutoff times $(r/R)^\alpha$ or its reciprocal
power has uniformly bounded first Fourier moment in $y$. Applying the
cutoff estimate of Section~\ref{engfr:section} in both directions,
we may thus replace the weight in $Z$ by $R^{-s}P_n$ and the axial
weight in $\ForcingSpace$ by $R^{-s}LR$. The total ratio is bounded by
\[
 C(1+|j|/P_{n'})(1+(|j|+|h|)/Q_{n'}) .
\]
For the terms of order zero and one, by the Cauchy--Schwarz inequality, we have
$\|(1+|j|+|h|)\widehat C_j(h)\|_{\ell^1L^1}\lesssim e$.
For the quadratic terms, we have
$\|(j^2+|jh|)\widehat C_j(h)\|_{\ell^2L^1}\lesssim e$,
since the integral of $(j^2+|jh|)^2/[\langle j\rangle^2(1+j^2+h^2)^2]$
in $h$ is uniformly bounded.

\emph{Step 3. Summation over the angular modes.} Let $u_{n'}(\eta)$ be the weighted Fourier input.
The linear terms convolve it with the $\ell^1L^1$ kernel above. For the quadratic terms, let
\[
 b_j=\int_{\mathbb R}(j^2+|jh|)|\widehat C_j(h)|\,dh,\qquad
 v_{n'}=\frac{\|u_{n'}\|_{L^2_\eta}}{P_{n'}Q_{n'}} .
\]
By Young's inequality in $\eta$, the output on the mode $n$ has $L^2_\eta$ norm at most
$(b*v)_n$. Since $P_{n'}Q_{n'}\gtrsim\langle n'\rangle$, by Young's inequality in $n'$ and the Cauchy--Schwarz inequality, we obtain
\[
 \|b*v\|_{\ell^2}\le\|b\|_{\ell^2}\|v\|_{\ell^1}
 \lesssim e\Big(\sum_{n'}\langle n'\rangle^{-2}\Big)^{1/2}
                \|u\|_{\ell^2L^2_\eta}.
\]
This proves \eqref{engfr:mult}. For the axial component of $\ForcingSpace$, only the one-sided symbol depends on the angular order.
\end{proof}

\subsection{Shear pressure in the strong data norms}
\begin{lemma}[Pressure forced by the shear in the differentiated norms]\label{rw15:shear}
For a scalar $\phi$, we define $p_\phi$ by
\[
 \Delta_l p_\phi=-4l\phi+\operatorname{div}_l E_\phi,\qquad
 \partial_n p_\phi=(E_\phi)_h\cdot n,\qquad E_\phi=(I-H)\nabla_l p_\phi.
\]
We write $Q=(L,\Omega,d^{-1})$ with $d=1-\Re\lambda$ in Region V and
$\Lambda_n=(1+n^2+L^2a_0^2)^{1/4}$, with $a_0=R$ in III and $a_0=1$
in IV and V. For $b>0$ and $0<\sigma<\min(1/4,1-s)$ let
$\xi=1+(Lr+b/r)^{-\sigma}$. Then, uniformly in $b$, the error in the shear pressure satisfies
\begin{equation}\label{engfr:shear}
 \|\nabla_l^j E_\phi\|_{\mathcal W}
    \le C_s eL\|\nabla_l^{j-1}\phi\|_{\mathcal W},\qquad
 \begin{cases}
 j=1,&\mathcal W=Z,\ wQ,\ w\Lambda,\ wQ\Lambda,\\
 j=2,&\mathcal W=\xi,\ \Lambda .
 \end{cases}
\end{equation}
An operator listed as a weight is applied before the $L^2$ norm on the disk is taken.
\end{lemma}
\begin{proof}
\emph{Step 1. The shear source.} Let $\Phi=-i\PlanePoint\cdot v_h$. Since $D_{\PlanePoint}(il(\lambda-r^2))=-2il\PlanePoint$ and $\operatorname{div}_lv=0$, we have
\begin{align*}
 \operatorname{div}_l\!\left(il(\lambda-r^2)v\right)
 &=il(\lambda-r^2)\operatorname{div}_lv-2il\PlanePoint\cdot v_h=2l\Phi,\\
 \operatorname{div}_l\!\left(-2(\PlanePoint\cdot v_h)e_3\right)
 &=-2il \PlanePoint\cdot v_h=2l\Phi .
\end{align*}
Both terms have zero normal flux at the wall, and moving their divergences to the right-hand side gives $-4l\Phi$.
Apply Lemma~\ref{rw15:disk} to each scalar pressure mode $n$, retaining
the same mode of $(\phi,E_r,E_\theta,E_3)$ in the equation and in the
normal flux. When $b>1$, $\xi\asymp1$. To sum with the angular weights,
use
\[
 E_1\pm iE_2=e^{\pm i\theta}(E_r\pm iE_\theta),\qquad
 \partial_1\pm i\partial_2=e^{\pm i\theta}(\partial_r\pm i r^{-1}\Omega).
\]
The shifts have size at most three, and for $|h|\le3$,
$\Lambda_{n+h}\asymp\Lambda_n$ and
$L+|n+h|+d^{-1}\asymp L+|n|+d^{-1}$. For $Z$ use
$w(1+|n|)$ and $Lrw$ separately. Squaring and summing gives the
first inequality in Step~4.

\emph{Step 2. The products for $j=1$.} Let $M=(1+L^2a_0^2)^{1/2}$ and
\[
 \|u\|_{H_M^{1/2}}\asymp M^{1/2}\|u\|_2+\||D_\theta|^{1/2}u\|_2 .
\]
Let $B=1$ or $\Lambda$. Interpolating the $L^2_\theta$ and $H^1_\theta$
product estimates gives
$\|B(fu)\|_{L^2_\theta}\lesssim\|f\|_{H^1_\theta}\|Bu\|_{L^2_\theta}$
uniformly in $M$. As in Lemma~\ref{rw15:coords}, radial integration gives
\[
 \sup_r\|BU(r)\|_{L^2_\theta}
 \lesssim \|BU\|_{L^2(1/2<r<1)}
 +\Big(\int_0^1r^{2s-1}\,dr\Big)^{1/2}\|wB\partial_r U\|_2
 \lesssim_{s,\ell_0}\|wB\nabla_l U\|_2 .
\]
Here $\partial_r=e_r\cdot D_{\PlanePoint}$ and $L\ge\ell_0$.
The only term in $\Omega D_{\PlanePoint}(CU)$ with two derivatives on
the coefficient satisfies
\begin{align*}
 \|w B((\Omega D_{\PlanePoint}C)U)\|_2
 &\lesssim\|wr D_{\PlanePoint}^2C\|_{L^2(rdr;H^1_\theta)}
          \sup_r\|BU(r)\|_{L^2_\theta}\\
 &\lesssim e\|wB\nabla_l U\|_2 .
\end{align*}
For the remaining terms use the $L^\infty_r H^1_\theta$ bounds on
$C,\Omega C,D_{\PlanePoint}C$ in \eqref{engfr:static}. The factors
$Lr,L,d^{-1}$ commute with multiplication, and the axial derivative
$ilU$ controls $U$ with the same weight.

\emph{Step 3. The products for $j=2$.} For $\mathcal W=\Lambda$, the term $(D_{\PlanePoint}^2C)U$ is bounded by
$D_{\PlanePoint}^2C\in L^2(rdr;H^1_\theta)$ and
$\sup_r\|U(r)\|_{H_M^{1/2}}\lesssim\|\Lambda\nabla_l^2U\|_2$.
The second bound follows from the embedding $H^2\hookrightarrow
L^\infty$ on the disk for $\Lambda U$, where the
derivatives commute up to bounded shifts. For $\mathcal W=\xi$, we use $\xi\lesssim w$,
\eqref{engfr:static} and the same unweighted embedding for $U$.
Therefore, we have
\[
 \|\nabla_l^j(CU)\|_{\mathcal W}\lesssim e\|\nabla_l^jU\|_{\mathcal W} .
\]

\emph{Step 4. Conclusion.} Let $U=\nabla_l p_\phi$. By the Neumann estimate with parameter and the
product bound, we have, for each of the stated pairs $(j,\mathcal W)$,
\begin{align*}
 \|\nabla_l^jU\|_{\mathcal W}
 &\le C_0\big(L\|\nabla_l^{j-1}\phi\|_{\mathcal W}
                    +\|\nabla_l^j E_\phi\|_{\mathcal W}\big),\\
 \|\nabla_l^j E_\phi\|_{\mathcal W}&\le C_1e\|\nabla_l^jU\|_{\mathcal W}.
\end{align*}
To justify these estimates for the variational solution, start with
$U_0=0$ and define $U_{m+1}=\nabla_l p_{m+1}$ by the flat Neumann
problem of the lemma with $E_\phi$ replaced by $(I-H)U_m$.
The preceding bounds applied to the differences yield
\[
 \|\nabla_l^j(U_{m+1}-U_m)\|_{\mathcal W}
 \le C_0 C_1 e\|\nabla_l^j(U_m-U_{m-1})\|_{\mathcal W},\qquad m\ge1 .
\]
If $C_0C_1e\le1/2$, the series converges in this norm and also
in $L^2$, since the axial derivatives include $(il)^j$.
Passing to the limit in the weak Neumann problem identifies its limit
with $U$. Summing the series gives
$\|\nabla_l^jU\|_{\mathcal W}\le2C_0L\|\nabla_l^{j-1}\phi\|_{\mathcal W}$,
which proves \eqref{engfr:shear} including the zero angular Fourier mode.
\end{proof}

\subsection{Common graph and continuity in time}
Throughout this subsection, we fix $s=1/2$. We choose a coordinate time
$t_*$ and freeze the values $a_*$, $G_*$ and $H_*$ at this time as functions of $\PlanePoint$.
The frozen problem is the stationary equation
\[
 (z+il(1-r^2))v-2(\PlanePoint\cdot v_h)e_3
 -\nu a_*^{-1}(G_*:D_{\PlanePoint}^2-l^2)v+H_*\nabla_l p=F,\qquad
 \operatorname{div}_l v=0,\quad v|_{\partial D}=0.
\]
For $a_*=1$, $G_*=I$ and $H_*=I$, this is the flat problem of
Sections~\ref{eng:atlas}--\ref{engax:sec}. For the coefficients at $t_*$,
we move their differences from these flat values to the right-hand side.
The five regional bounds measure this new force differently, and
the following norm contains the three velocity estimates which follow from all of them.
Let $\mu=\nu L^2\le2$, and let
\begin{equation}\label{engfr:graph}
 {\cal G}_l(v)=\nu\|\nabla_l v\|_{\VelocitySpace_s}
     +\nu\mu^{1/3}\|\nabla_l^2 v\|_{\ForcingSpace}
     +\sqrt\nu L\,\|\Phi\|_Z .
\end{equation}
Here $\VelocitySpace_s$ weights the horizontal components by
$w(rL^2,L,\Omega^2/r)$ and the axial component by
$w(1,Lr,\Omega)L$.

\begin{proposition}[Uniform estimate for the frozen no-slip problem]\label{rw15:frozen}
Let $s=1/2$ and $0<\nu L^2\le2$, and let the spectral parameter belong to the
common strip of the five flat estimates. At a coordinate time with
energy at most $e_*$, the frozen no-slip solution with the physical
right-hand side $F$ satisfies
\begin{equation}\label{engfr:frozen}
 {\cal G}_l(v)+\nu\|(\partial_r v_h,\Delta_l\Phi)\|_{H_l^{1/2}(\partial D)}
          \le C_{s,\ell_0}\|F\|_{\ForcingSpace} .
\end{equation}
\end{proposition}
\begin{lemma}[The data pressure and the viscous error]\label{der:frozen-rough-pressure}
Let $\mathcal Dv=a^{-1}(G:D_{\PlanePoint}^2-l^2)v$ and
$\mathcal H_2=\nu\mathcal B_{\ForcingSpace}(\nabla_l^2 v)$, and define $p_d$ by
\[
 (H\nabla_l p_d,\nabla_l b)=(F+\nu\mathcal Dv,\nabla_l b)
                 \qquad(b\in H^1(D)).
\]
Then
\[
 \mathcal B_Z(\nabla_l p_d)\lesssim\mathcal B_{\ForcingSpace}(F)+\mathcal H_2,
 \quad
 \mathcal B_{\ForcingSpace}\big(\nu(\mathcal D-\Delta_l)v+(I-H)\nabla_l p_d\big)
 \lesssim e(\mathcal B_{\ForcingSpace}(F)+\mathcal H_2).
\]
\end{lemma}
\begin{proof}
The variational equation and the viscous difference are
\begin{align*}
 \nabla_l p_d&=P_l\big(F+\nu\mathcal Dv+(I-H)\nabla_l p_d\big),\\
 (\mathcal D-\Delta_l)v&=(G/a-I):D_{\PlanePoint}^2v-(a^{-1}-1)l^2v.
\end{align*}
Here $P_l$ denotes the projection onto gradients defined by the weak Neumann problem. The first line follows from $H\nabla_lp_d=\nabla_lp_d-(I-H)\nabla_lp_d$, and it includes the normal flux of $F+\nu\mathcal Dv$.
The two coefficients in the second line act separately on each velocity
component. First fix the parameters and take $F,\nabla_l^2v$ in the
ordinary data norm. For $\mathcal T U=P_l((I-H)U)$,
Lemma~\ref{rw15:weak} and \eqref{engfr:static} give
\[
 \|\mathcal T U\|_Z\lesssim\|(I-H)U\|_{\ForcingSpace}
 \lesssim e\|U\|_Z,\qquad
 \nabla_l p_d=\sum_{m\ge0}\mathcal T^mP_l(F+\nu\mathcal Dv).
\]
Indeed the series converges in $Z$ for small $e$. Since $L>0$, the
potentials converge in $H^1(D)$, and the limit solves the variational
equation. In particular $D_p=\mathcal B_Z(\nabla_l p_d)<\infty$.
By Lemmas~\ref{rw15:mixed} and~\ref{rw15:mult}, we have
\begin{align*}
 \nu\mathcal B_{\ForcingSpace}((\mathcal D-\Delta_l)v)&\le C e\mathcal H_2,\qquad
 \mathcal B_{\ForcingSpace}((I-H)\nabla_l p_d)\le Ce D_p,\\
 D_p&\le C_0\big(\mathcal B_{\ForcingSpace}(F)+(1+Ce)\mathcal H_2\big)+C_1 e D_p .
\end{align*}
Taking $C_1e_*\le1/2$ in the last line, we get $D_p\le2C_0(\mathcal B_{\ForcingSpace}(F)+(1+Ce)\mathcal H_2)$. Substituting this bound into the first line gives the second assertion.
For fixed parameters the wall weights and the capped symbols have
strictly positive lower bounds uniform in $n$, so this argument
applies to all data of finite regional norm.
\end{proof}

The physical wall traces satisfy the regional reconstruction bound of
 Lemma~\ref{der:frozen-wall-trace}.

We first prove the a priori estimate for smooth solutions. The
argument for the inverse on the completed space following
Lemma~\ref{node:frozen-full-domain} extends it to general data.
Only the smooth estimate is needed to construct that inverse.

\begin{proof}[Proof of Proposition~\ref{rw15:frozen}]
\emph{Step 1. The force produced by the frozen coefficients.}
We give the comparison of the data norms, since an estimate of the
pressure error in the ordinary force norm alone would lose powers of
$\nu$. All modal norms in this step are summed in $\ell^2_n$.
Write $N=|n|$, $p_n=(1+n^2+L^2)^{1/2}$ and $t_0=\nu/L$. We take the same exponent $\sigma=1/8$ in the radial weights of II and III (denoted by $\eta$ in Section~\ref{engax:sec}).
In Region I move the full pressure error to the right. By
\eqref{engout:leftgraph-est} and the ordinary multiplication estimate,
\begin{align*}
 E_{\rm I}&:=L\|rw\Phi\|_2+\nu\|\nabla_l^2v\|_{\ForcingSpace}
                 +\|\nabla_l p\|_{\ForcingSpace}\\
 &\lesssim \|F\|_{\ForcingSpace}
   +\|\nu(\mathcal D-\Delta_l)v+(I-H)\nabla_l p\|_{\ForcingSpace}
 \lesssim \|F\|_{\ForcingSpace}+eE_{\rm I}.
\end{align*}
The pressure here is that of the given solution. In the other
regions write $p=p_d+p_\Phi$, so the flat force is
\[
 F+\underbrace{\nu(\mathcal D-\Delta_l)v+(I-H)\nabla_l p_d}_{F_d}
       +E_\Phi,\qquad E_\phi=(I-H)\nabla_l p_\phi .
\]
By Lemma~\ref{der:frozen-rough-pressure},
$\mathcal B_{\ForcingSpace}(F_d)
 \lesssim e(\|F\|_{\ForcingSpace}+\nu\mathcal B_{\ForcingSpace}(\nabla_l^2v))$.
We next compare the cost of $E_\Phi$ with the displacement terms of
the same flat estimate. The factor $e$ in each comparison follows
from~\eqref{engfr:shear}.

\smallskip
\noindent\emph{Region II.}
Put $r_{\rm II}=|\lambda|^{1/2}+t_0^{1/4}$,
$\xi_0=1+(Lr+r_{\rm II}/r)^{-\sigma}$ and
$\xi_n=1+[(1+N)(Lr+r_{\rm II}/r)]^{-\sigma}$.
When $r_{\rm II}>1$, the weight $\xi_0$ is comparable to one.
In \eqref{engout:center-inputs}, the coefficient of the strong source
is $t_0^{1/2-s/4}N^{-s/2}$ for $N\ge1$, whereas
$\nu e_a=Lt_0^{1/2-s/4}N^{1-s/2}$. For $n=0$ the corresponding
coefficients in Lemmas~\ref{rw14:IImer} and~\ref{rw14:IIswirl}
are $t_0^{(2-s)/4}$ and $Lt_0^{(2-s)/4}$, respectively, for the
force and the displacement. Since $\xi_0\le (1+N)^\sigma\xi_n$,
the total cost is bounded by
\begin{align*}
 t_0^{1/2-s/4}\|\xi_0\nabla_l^2E_\Phi\|_2
 &\lesssim eLt_0^{1/2-s/4}\|\xi_0\nabla_l\Phi\|_2\\
 &\lesssim eLt_0^{1/2-s/4}
 \left(\sum_n(1+N)^{2-s}\|\xi_n\nabla_l\Phi_n\|_2^2\right)^{1/2}.
\end{align*}
In particular, the angular weight on the right is applied to the
input displacement. No commutation of $H$ with a modal projection is used.

\smallskip
\noindent\emph{Region III.}
Take $K_n=(1+n^2+L^2R^2)^{1/2}$, $\Lambda_n=\sqrt{K_n}$,
$b_c=(t_0/R)^{1/3}$, $A_0=R^{-s}\sqrt{\nu L}$ and
$\xi=1+(Lr+R/r)^{-\sigma}$. Use one decomposition
$\Phi=\Phi_1+\Phi_2$ from the interior estimate, and include both
$\|\Lambda\nabla_l\Phi_1\|_2$ and $\|\xi\nabla_l\Phi_1\|_2$
in its cost. For $n\ne0$, the latter observation follows from
Lemma~\ref{rw09:exterior} with the same $\Phi_1$: off the enlarged
ring it equals $\Phi$, and on the ring $\xi\lesssim1$.
For $n=0$, Proposition~\ref{rw14:IIImer} already includes this weight.

For $E_{\Phi_1}$ use the data with two derivatives. The additional
term of Lemma~\ref{rw09:exterior} is bounded by
$(A_0/L)\|\xi\nabla_l^2E_{\Phi_1}\|_2$ by the pointwise formula for
$g/r$ at the end of its proof. In the axisymmetric estimate the factor
$\sqrt{K_0}\,\xi$ is bounded by $C(\sqrt{K_0}+\xi)$: if $LR\le1$
then $K_0\le\sqrt2$, and otherwise $Lr+R/r\ge2\sqrt{LR}$.
Thus~\eqref{engrec:strong}, Proposition~\ref{rw09:coupled}
and Lemma~\ref{rw14:IIIswirl} give the following bound for the cost:
\[
 \frac{A_0}{L}
 \|(\Lambda,\xi)\nabla_l^2E_{\Phi_1}\|_2
 \lesssim eA_0\|(\Lambda,\xi)\nabla_l\Phi_1\|_2 .
\]
For $E_{\Phi_2}$ use the data with one derivative. By
\eqref{engrec:strongZ} and $r\asymp R$ on the support of $\Phi_2$,
\[
 b_c\|\nabla_lE_{\Phi_2}\|_Z
 \lesssim eLb_c\|\Phi_2\|_Z
 \lesssim eR^{-s}Lb_c
 \left(\sum_n K_n^2\|\Phi_{2,n}\|_2^2\right)^{1/2}.
\]
Only the displacement is localized here. The pressure and its
derivatives need not be supported on the ring.

\smallskip
\noindent\emph{Regions IV and V.}
Put $\delta=t_0^{1/3}$ and $\Lambda_n=\sqrt{p_n}$.
In IV, Corollary~\ref{rw10:wallsmoothphys} and
Lemma~\ref{rw14:IVwall} give the cost
\[
 \sqrt{\delta}\|w\Lambda\nabla_lE_\Phi\|_2
 \lesssim eL\sqrt\delta\|w\Lambda\Phi\|_2.
\]
For Step~3 we keep both displacement terms from
\eqref{engout:wallphys} and \eqref{engax:IV}. Thus in IV we set
\[
 D_\lambda(\Phi)=
 \sqrt{\nu L}\|\Lambda\nabla_l\Phi\|_2+
 L\sqrt\delta\|w\Lambda\Phi\|_2 .
\]
Here $\sqrt{\nu Lp_0}\asymp_{\ell_0}\sqrt\nu L$ and
$\|\nabla_l\Phi_0\|_2\lesssim\|D_0\Phi_0\|_s$ for the axisymmetric mode.

In V, write $q_n=p_n+d^{-1}$, $Q=(L,\Omega,d^{-1})$.
Use Corollary~\ref{rw13:physical} and Proposition~\ref{rw14:Vphysical}.
The two costs are bounded by
\begin{align*}
 \delta^{3/2}\big(\|\Lambda\nabla_l^2E_{\Phi_1}\|_2+
      \|wQ\Lambda\nabla_lE_{\Phi_1}\|_2\big)
 &\lesssim e\sqrt{\nu L}\big(\|\Lambda\nabla_l\Phi_1\|_2+
                        \|wQ\Lambda\Phi_1\|_2\big),\\
 \delta\|wQ\nabla_lE_{\Phi_2}\|_2
 &\lesssim eL\delta\|wQ\Phi_2\|_2 .
\end{align*}
Indeed, $\delta^{3/2}L=\sqrt{\nu L}$ and
$\|wQ\phi\|_2^2\asymp\sum_n q_n^2\|w\phi_n\|_2^2$.
For $n=0$ the factor $q_0$ may be much larger than $L$.
Here we use $q_0\|\Phi_{1,0}\|_s$ in~\eqref{engax:V} before
discarding any radial weight.

\smallskip
\noindent\emph{Absorption.}
Write $D_\lambda$ for the sum of the displacement norms on the
right of the preceding estimates, without the factor $e$. In III
and V, respectively, this means
\begin{align*}
 D_{\rm III}&=A_0\|(\Lambda,\xi)\nabla_l\Phi_1\|_2
     +R^{-s}Lb_c\Big(\sum_n K_n^2\|\Phi_{2,n}\|_2^2\Big)^{1/2},\\
 D_{\rm V}&=\sqrt{\nu L}
  \big(\|\Lambda\nabla_l\Phi_1\|_2+\|wQ\Lambda\Phi_1\|_2\big)
         +L\delta\|wQ\Phi_2\|_2 .
\end{align*}
In III we allow $\Phi_2$ on the enlarged critical annulus $r\asymp R$
containing the supports in Propositions~\ref{rw09:coupled}
and~\ref{rw14:IIImer}. In V we allow $\Phi_2$ on $[1/2,1]$.
We first take smooth splittings with zero trace and then their
completion in the indicated norms. In particular, neither cost
requires a radial derivative of $\Phi_2$. Set
\[
 E_\lambda=\nu\mathcal B_{\ForcingSpace}(\nabla_l^2 v)
    +\nu\|(\partial_r v_h,\Delta_l\Phi)\|_{H_l^{1/2}(\partial D)}
    +\inf_{\Phi=\Phi_1+\Phi_2}D_\lambda(\Phi_1,\Phi_2)
\]
in II--V, using a single displacement in II and IV. The estimates for
the Laplacian pass to the Hessian by~\eqref{engrec:ell}, and the
traces follow from Lemma~\ref{der:frozen-wall-trace}.
The flat estimates apply separately to the rough source and each of
the other sources. Add their output decompositions, which have the
same support restrictions. For every admissible \emph{input}
decomposition we have therefore proved
\[
 E_\lambda\le C_0\|F\|_{\ForcingSpace}
   +C_1e\big(\nu\mathcal B_{\ForcingSpace}(\nabla_l^2v)
                +D_\lambda(\Phi_1,\Phi_2)\big).
\]
The choice $\Phi_1=\Phi$, $\Phi_2=0$ has finite cost for a smooth
solution at fixed parameters. Taking the infimum on the right now
gives $E_\lambda\le 2C_0\|F\|_{\ForcingSpace}$ when $C_1e_*\le1/2$.
Enlarging $C_0,C_1$ once includes Region I with $E_\lambda=E_{\rm I}$
and its trace bound. None of these constants depends on the splitting.

\emph{Step 2. The Hessian.} In the variables of Step~2 of
Lemma~\ref{rw15:mult}, $m_n\ge Q_n/(Q_n^2+B^2)^{1/2}
\gtrsim\min(1,Q_n/B)$. In this comparison use the equivalent $p_n=(n^2+L^2)^{1/2}$ and put $q=p_n$
in III and $q=p_n+d^{-1}$ in V. Since $\mu=t_0L^3\le2$, we have
\begin{align*}
 Q_n/B&\ge LR(t_0/R^4)^{1/3}
       =\mu^{1/3}R^{-1/3}\ge\mu^{1/3} &&\text{in III},\\
 Q_n/B&=q\delta\ge L t_0^{1/3}=\mu^{1/3} &&\text{in V},\\
 \min\{1,(t_0q^3)^{1/4}\}&\ge\min\{1,\mu^{1/4}\}\gtrsim\mu^{1/3}
       &&\text{on both wall bands}.
\end{align*}
In II, we have $\nu L^3\le C_0$, so that $t_0p_n^2\ge\nu L
\ge\mu^2/C_0$ and $\rho_n\ge\min(1,(t_0p_n^2)^{1/8})\gtrsim\mu^{1/3}$.
For each weighted Cartesian entry $g$ we therefore obtain by Plancherel
\[
 \mu^{1/3}\|g\|_2\lesssim
 \|\rho_n(1-\chi)g\|_2+\|\chi g\|_M ,
\]
with $\chi=0$ in I, II and IV, and $\rho_n=1$ in I and IV.
For the gradient it is essential to use the mixed Dirichlet estimate
\eqref{engrec:ell} before passing to the ordinary Hessian norm.
Indeed, $v|_{\partial D}=0$ and contraction of the Hessian over
the derivative indices commutes with the regional multipliers. Thus
\begin{align*}
 \nu\|\nabla_l v\|_{\VelocitySpace_s}
 &\lesssim \nu\mathcal B_{\ForcingSpace}(\Delta_l v)
 \lesssim \nu\mathcal B_{\ForcingSpace}(\nabla_l^2v),\\
 \nu\mu^{1/3}\|\nabla_l^2v\|_{\ForcingSpace}
 &\lesssim \nu\mathcal B_{\ForcingSpace}(\nabla_l^2v)
 \lesssim E_\lambda .
\end{align*}
This keeps the factor $\mu^{1/3}$ only on the Hessian.

\emph{Step 3. The displacement.} In I, by the Cauchy--Schwarz inequality in $\theta$ and in $r$ and $\int |\Omega\Phi|^2d\theta
=-\Re\int\bar\Phi\,\Omega^2\Phi\,d\theta$, we have
\[
 \|w\Phi\|_2^2+\|w\Omega\Phi\|_2^2
 \le \|rw\Phi\|_2\big(\|w\Phi/r\|_2+\|w\Omega^2\Phi/r\|_2\big).
\]
Since $\Omega \PlanePoint=\PlanePoint^\perp$ and $\Omega\PlanePoint^\perp=-\PlanePoint$, we have
\[
 i\Omega^2\Phi=-\PlanePoint\cdot v_h+2\PlanePoint^\perp\cdot\Omega v_h+\PlanePoint\cdot\Omega^2v_h,
 \qquad \Omega^2v_h=\PlanePoint^\perp\cdot D_{\PlanePoint}\Omega v_h .
\]
We divide by $r$ and multiply by $wL$. The terms $L(v_h,\Omega v_h)$ are bounded by the part $l^2 v_h$ of the Hessian, since $L\ge\ell_0$. The last term is bounded by the components $(D_{\PlanePoint},\Omega D_{\PlanePoint})(ilv_h)$, since $r\le1$ and $D_{\PlanePoint}\Omega-\Omega D_{\PlanePoint}$ is of first order. Therefore,
\[
 \nu L^2\|(w\Phi,w\Omega\Phi)\|_2^2
 \lesssim (L\|rw\Phi\|_2)(\nu\|\nabla_l^2v\|_{\ForcingSpace}).
\]
Taking the square root, we obtain the bounds for the first and the third terms in the $Z$ norm. For the middle term, we use $\sqrt\nu L\le\sqrt2$.

In II--V, for the unsplit displacement or the first part $\Phi_1$, we use
$\|\phi\|_Z\lesssim_{\ell_0,s}\|\nabla_l\phi\|_2$
for scalar $\phi$, by \eqref{engfr:hardy}, $rw\le1$ and
$|\Omega\phi|\le r|D_{\PlanePoint}\phi|$. At $s=1/2$ we have
\begin{align*}
 \frac{\sqrt\nu L}{\nu t_0^{-1/2-s/4}}
 &=\sqrt L\,t_0^{s/4}=(\nu L^3)^{1/8}\le C_0^{1/8}
       &&\text{in II},\\
 R^{-s}\sqrt{\nu L}\Lambda_n
 &\ge R^{-s}\sqrt{\nu L}\sqrt{LR}=\sqrt\nu L
       &&\text{in III},\\
 \sqrt{\nu L}\Lambda_n&\ge\sqrt\nu L&&\text{in IV and V}.
\end{align*}
For the second part, put $K=(1+n^2+L^2R^2)^{1/2}$ in III.
Using $r\asymp R$ on its support in III and $q\ge1+|n|$ in V gives
\begin{align*}
 \sqrt\nu L\|\Phi_2\|_Z
 &\lesssim\mu^{1/6}R^{1/3}
       \big(R^{-s-1/3}L\delta K\|\Phi_2\|_2\big)&&\text{in III},\\
 \sqrt\nu L\|\Phi_2\|_Z
 &\lesssim\mu^{1/6}\big(L\delta q\|w\Phi_2\|_2\big)&&\text{in V}.
\end{align*}
The factors outside the parentheses are bounded. Sum the squares
over $n$ and take the infimum over the splittings.

By Lemma~\ref{der:frozen-wall-trace}, we also have the boundary term in \eqref{engfr:frozen}. This completes the proof.
\end{proof}

\begin{remark}[The weight at the axis]\label{axn:frozen-endpoint}
Even for flat coefficients, the graph inequality \eqref{engfr:frozen}
fails if $s=1/2$ is replaced by $s=1$. To see this, fix $l\ne0$ and $0<\nu L^2\le2$,
let $\chi$ be a smooth radial cutoff equal to one on $r<r_0$ and to zero
near $r=1$, and let, at $\lambda=0$,
\[
 v_h=\chi(r)(-\PlanePoint_2,\PlanePoint_1),\qquad v_3=p=0.
\]
Then $\operatorname{div}_{\PlanePoint}v_h=0$ and $\PlanePoint\cdot v_h=0$. On $r<r_0$, the field $v_h$ is linear, so that $\Delta_{\PlanePoint}v_h=0$, and the
flat equation gives $F_h=(\nu L^2-ilr^2)v_h$ and $F_3=0$. Thus,
$|F_h|+|\Omega F_h|\lesssim r$ there, and $\sup_{1/2\le s<1}\|F\|_{\ForcingSpace}<\infty$.
However, $\partial_{\PlanePoint_1}(ilv_2)=il$ on the same disk, so that
\[
 \|\nabla_l^2v\|_{\ForcingSpace}^2\ge
 2\pi L^2\int_0^{r_0}r^{1-2s}\,dr
 =\frac{2\pi L^2r_0^{2-2s}}{2-2s}.
\]
Therefore, the constants in graph estimates of this form are unbounded as the exponent approaches one.
\end{remark}

To eliminate the pressure in the frozen problem, let
\[
 B_t v=il(1-r^2)v-2(\PlanePoint\cdot v_h)e_3-\nu\mathcal D_t v ,
\]
and, for the matrix $H=H_t$, let $q_H$ solve
\[
 (H\nabla_lq_H,\nabla_l b)=(f,\nabla_l b),\qquad
 \Pi_H f=f-H\nabla_lq_H .
\]
If $f=H\nabla_l h$, then
$q_H=h$ and $\Pi_H f=0$. If $(f,\nabla_l b)=0$ for all $b$, then
$q_H=0$ and $\Pi_H f=f$. Since $(\Pi_Hf,\nabla_lb)=0$ for all $b$, we have $\Pi_H^2=\Pi_H$. Applying $\Pi_{H_t}$
to the stationary equation and using $\Pi_{H_t}(H_t\nabla_lp)=0$, we obtain
\[
 z v+B_t v+H_t\nabla_l p=F
 \quad\Longrightarrow\quad
 (z+\Pi_{H_t}B_t)v=\Pi_{H_t}F .
\]
For $H=I$, we have $\Pi_I=I-P_l$.

\begin{lemma}[Common domain of the frozen generators]\label{rw15:domain}
For $e\le e_*$ sufficiently small, $\Pi_H$ is bounded on $\ForcingSpace$, uniformly
in $l$. On the solenoidal $L^2$ space with zero normal trace in the weak sense,
$\mathcal A_t=\Pi_{H_t}B_t$ has the common domain
\[
 \mathscr D_l=\{v\in H^2(D)^3\cap H^1_0(D)^3:
                \operatorname{div}_l v=0\}
\]
and has compact resolvent for each fixed $(\nu,l)$.
\end{lemma}
\begin{proof}
\emph{Choice of representatives.} We use the representatives continuous
in $H^1(D)$ for $\eta$ and in $\mathbb R$ for $a$, given by
\eqref{seriesII:coef-size} and the zero wall trace. At any prescribed
time, take a sequence of times satisfying the essential bounds and
approaching that time. Weak compactness of the bounded spatial derivatives
and their identification in distributions give the same bounds at the
prescribed time. Thus \eqref{engfr:static} holds also at every freezing
endpoint.

\emph{Step 1. The projection.} For smooth data $f$, let $q_H$ be the solution of the variational
pressure problem, and let $q_I$ be its flat counterpart. Taking $b=q_H$ and using $H\ge(1-Ce)I$, we get
$\|\nabla_l q_H\|_2\le(1-Ce)^{-1}\|f\|_2$. Subtracting the two pressure
equations and the two projections, we get
\begin{align*}
 \nabla_l(q_H-q_I)&=P_l((I-H)\nabla_lq_H),\\
 (\Pi_H-\Pi_I)f&=(I-P_l)(I-H)\nabla_lq_H,\qquad
 \|(\Pi_H-\Pi_I)f\|_2\lesssim e\|f\|_2 .
\end{align*}
For $f\in\ForcingSpace$ the axial component need not belong to $L^2(D)$.
To justify the weighted estimate without assuming regularity of the
pressure, set $\mathcal T_H U=P_l((I-H)U)$. By \eqref{engfr:plain},
\eqref{engfr:static} and the angular product rule,
\[
 \|\mathcal T_H U\|_Z\le Ce\|U\|_Z,\qquad
 U=\sum_{j=0}^{\infty}\mathcal T_H^j P_l f\quad\text{in }Z
 \qquad(Ce<1).
\]
The series consists of gradients and converges in $L^2$. Since
$L>0$, the potentials converge in $H^1(D)$. Testing
$U=P_l(f+(I-H)U)$ against $\nabla_l b$ identifies $U=\nabla_l q_H$
by coercivity. The axial term is well defined by
$\|r^{s-1}b\|_2\lesssim_s\|b\|_{H^1(D)}$. We obtain
\[
 \|\nabla_l q_H\|_Z
 \le C\|f\|_{\ForcingSpace}+Ce\|\nabla_lq_H\|_Z,\qquad
 \|\Pi_H f\|_{\ForcingSpace}\le\|f\|_{\ForcingSpace}+C\|\nabla_lq_H\|_Z .
\]
Taking $Ce_*\le1/2$, we obtain the uniform bound. The functional
$f\mapsto(f,\nabla_l b)$ is continuous on $\ForcingSpace$ for fixed
$b\in H^1(D)$, and $(\Pi_H f,\nabla_l b)=0$ for every such $b$.
Conversely, a solenoidal $f$ with zero normal trace satisfies $q_H=0$ and
$\Pi_H f=f$.

The projection also depends continuously on the coordinate time.
For $U_u=\nabla_l q_{H_u}[f]$, subtraction of the two equations gives
\[
 (I-\mathcal T_{H_t})(U_t-U_u)=P_l((H_u-H_t)U_u).
\]
Consequently
\[
 \|(\Pi_{H_t}-\Pi_{H_u})f\|_{\ForcingSpace}
 \lesssim_s\|H_t-H_u\|_{L^\infty_rH^1_\theta}\|f\|_{\ForcingSpace}.
\]
The coefficient on the right tends to zero by interpolation of
\eqref{engfr:time} with the radial $H^2$ bound in \eqref{engfr:static}.
In particular the projected force is strongly measurable for any strongly
measurable input.

\emph{Step 2. The domain.} Let $S_l=-\Pi_I\Delta_l$ on $\mathscr D_l$. Applying
Lemma~\ref{engaux:stokes} to $v(\PlanePoint)e^{ilz}$ on the fixed pipe, we have
$\|\nabla_l^2v\|_2\le C\|S_lv\|_2$, uniformly in the axial lattice.
For real $L\ge\ell_0$ the same argument uses the auxiliary period
$2\pi\lceil L/\ell_0\rceil/L\in[L_z,2L_z]$. The constants in that
proof are uniform on this interval. Indeed the Poincar\'e constants are
uniform by axial rescaling, the collar trace and divergence lift use the
actual axial frequency in $(1+n^2+l^2)^{1/2}$, and the interior
multiplier has norm at most one. The common period factor in the
squared norms cancels. By the bound for $\Pi_H-\Pi_I$ and $\nu\|(\mathcal D_t-\Delta_l)v\|_2\lesssim
\nu e\|\nabla_l^2v\|_2$, we get
\begin{align*}
 -\Pi_{H_t}\mathcal D_tv-S_lv
 &=-(\Pi_{H_t}-\Pi_I)\Delta_l v
       -\Pi_{H_t}(\mathcal D_t-\Delta_l)v,\\
 \|(\mathcal A_t-\nu S_l)v\|_2
 &\le C e\|\nu S_l v\|_2+C(1+L)\|v\|_2 .
\end{align*}
Here the last term comes from $ilWv-2(\PlanePoint\cdot v_h)e_3$. Let $\zeta>0$ and $R=(\zeta+\nu S_l)^{-1}$.
By the spectral theorem for the Stokes operator, we have $\|R\|\le\zeta^{-1}$ and
$\|\nu S_l R\|\le1$, so that
\[
 \|(\mathcal A_t-\nu S_l)R\|\le Ce+C(1+L)/\zeta<\tfrac12
\]
if $e_*$ is small and $\zeta$ is large. By $\zeta+\mathcal A_t=[I+(\mathcal A_t-\nu S_l)R](\zeta+\nu S_l)$, we obtain
\[
 (\zeta+\mathcal A_t)^{-1}
 = R\,[I+(\mathcal A_t-\nu S_l)R]^{-1},
\]
where the bracket has a bounded inverse given by the Neumann series. The right-hand
side is compact, since $R$ is compact, and its range is
$\operatorname{Ran}R=\mathscr D_l$ for every coordinate time.
\end{proof}

\begin{lemma}[Time dependence in the common graph]\label{rw15:increment}
Let $s=1/2$, let $v\in\mathscr D_l$ with $\mathcal G_l(v)<\infty$, and let the coordinate
energy be bounded by $e\le e_*$ between the times $u$ and $t$. Let
$D_t=\sqrt\nu|t-u|$. Then
\begin{equation}\label{engfr:increment}
  \|(\mathcal A_t-\mathcal A_u)v\|_{\ForcingSpace}
       \le C_{s,\ell_0} e(D_t^{3/4}+D_t)\,{\cal G}_l(v).
\end{equation}
\end{lemma}
\begin{proof}
\emph{Step 1. The difference of the operators.} We define $p_u[v]$ with the sign of the momentum equation, so that
$\mathcal A_uv=B_uv+H_u\nabla_l p_u[v]$ for zero applied force.
Since $\mathcal A_uv$ is solenoidal and $\Pi_{H_t}(H_t\nabla_l b)=0$ for every pressure $b$, we have
\begin{align*}
 \Pi_{H_t}\mathcal A_uv&=\mathcal A_uv,\\
 (\mathcal A_t-\mathcal A_u)v
 &=\Pi_{H_t}\big[(B_t-B_u)v-H_u\nabla_l p_u[v]\big]\\
 &=\Pi_{H_t}\big[(B_t-B_u)v+(H_t-H_u)\nabla_l p_u[v]\big].
\end{align*}

\emph{Step 2. The shear pressure.} The viscous pressure satisfies
$p_{d,u}=q_{H_u}[\nu\mathcal D_u v]$, so Step~1 of
Lemma~\ref{rw15:domain} gives
$\|\nabla_l p_{d,u}\|_Z\lesssim\nu\|\nabla_l^2v\|_{\ForcingSpace}$
including the natural flux. The remaining pressure is that of
Lemma~\ref{rw15:shear}, because the two shear terms have total divergence
$4l\Phi$ and zero normal component. Its proof with $j=1$ gives
$\|\nabla_l^2p_{\Phi,u}\|_Z\lesssim L\|\Phi\|_Z$. We also need the radial trace bound
\[
 \|\nabla_l p\|_{L^\infty_r H^1_\theta}
       +\|Lr\nabla_l p\|_{L^\infty_r L^2_\theta}
       \lesssim\|\nabla_l^2p\|_Z .
\]
Indeed, $w^2r=1$, so we can use $H^1(dr)\hookrightarrow L^\infty_r$
on $\nabla_l p$, $\Omega\nabla_l p$ and $Lr\nabla_l p$ with values
in $L^2_\theta$. Their undifferentiated norms are bounded by
$L^{-1}\|\nabla_l^2p\|_Z$ using the axial index. The radial derivatives
of the first two fields are controlled by $\partial_r=e_r\cdot D_{\PlanePoint}$
and $[\partial_r,\Omega]=0$ on Cartesian components. The radial derivative of $Lr\nabla_l p$ is bounded by
\[
 \|wL\nabla_l p\|_2+\|Lrw D_{\PlanePoint}\nabla_l p\|_2\le C\|\nabla_l^2p\|_Z .
\]
Let $U=\nabla_l p_{\Phi,u}$ and $\delta H=H_t-H_u$.
By the product rule, $H^1_\theta\hookrightarrow L^\infty_\theta$ and \eqref{engfr:time}, we get
\begin{align*}
 \|\delta H\,U\|_Z
 &\lesssim \|w\delta H\|_{L^2(rdr;H^1_\theta)}
 \big(\|U\|_{L^\infty_rH^1_\theta}
          +\|LrU\|_{L^\infty_rL^2_\theta}\big)\\
 &\lesssim e\nu|t-u|\,L\|\Phi\|_Z .
\end{align*}

\emph{Step 3. The viscous terms.} We interpolate between
\eqref{engfr:time} and \eqref{engfr:static}:
\[
 \|C(t)-C(u)\|_{L^\infty_r\mathcal H}
 \le C e\big((\nu|t-u|)^{3/4}+\nu|t-u|\big).
\]
Indeed, let $g$ denote $C(t)-C(u)$ and its bounded extension to the line, let
$a_1=\|g\|_{L^2_r\mathcal H}$ and $a_2=\|g\|_{H^2_r\mathcal H}$, and let $\widehat g$ be the Fourier transform in $r$.
For $K\ge1$, by the Cauchy--Schwarz inequality on the two frequency ranges, we have
\begin{align*}
 \int_{|\eta|\le K}\!\|\widehat g(\eta)\|_{\mathcal H}d\eta
  &\le (2K)^{1/2}a_1,\\
 \int_{|\eta|>K}\!\|\widehat g(\eta)\|_{\mathcal H}d\eta
  &\le \Big(2\int_K^\infty \eta^{-4}d\eta\Big)^{1/2}a_2
   \lesssim K^{-3/2}a_2 .
\end{align*}
If $a_1>0$, we take $K=\max\{1,(a_2/a_1)^{1/2}\}$. If $K>1$, both terms are bounded by $Ca_1^{3/4}a_2^{1/4}$, and if $K=1$, then $a_2\le a_1$. Therefore,
$\|g\|_\infty\lesssim a_1^{3/4}a_2^{1/4}+a_1$,
and the interpolated bound follows from $a_1\lesssim e\nu|t-u|$ and $a_2\lesssim e$.
Here we use the same radial extension bounded on both $L^2$ and $H^2$,
for instance the reflection $3g(x)-2g(2x)$ across $0$ at the point
$-x$ for small $x>0$, and its analogue at $1$, with fixed cutoffs.
The Hessian weight in \eqref{engfr:graph} gives
\[
 \frac{(\nu|t-u|)^{3/4}+\nu|t-u|}{(\nu L^2)^{1/3}}
 =L^{-2/3}\big(\nu^{1/24}D_t^{3/4}+\nu^{1/6}D_t\big).
\]
Let $h=|t-u|$ and
$\delta C=C(t)-C(u)$ for each diffusion or pressure coefficient.
Since the matrices preserve the horizontal and the axial subspaces in $\ForcingSpace$,
by pointwise multiplication in the angle, we have
\begin{align*}
 \|(B_t-B_u)v\|_{\ForcingSpace}+\|\delta H\nabla_l p_{d,u}\|_{\ForcingSpace}
 &\lesssim \max_C\|\delta C\|_{L^\infty_rH^1_\theta}
    \big(\nu\|\nabla_l^2v\|_{\ForcingSpace}+\|\nabla_l p_{d,u}\|_Z\big)\\
 &\lesssim e\big((\nu h)^{3/4}+\nu h\big)\nu\|\nabla_l^2v\|_{\ForcingSpace} .
\end{align*}
By $\nu hL\|\Phi\|_Z=D_t\sqrt\nu L\|\Phi\|_Z$,
$L^{-2/3}(\nu^{1/24}+\nu^{1/6})\lesssim_{\ell_0}1$ and the boundedness of $\Pi_{H_t}$ on $\ForcingSpace$, combining the viscous terms with the shear term of Step~2, we obtain \eqref{engfr:increment}.
\end{proof}

\paragraph{Completion in the graph norm.}
For $s=1/2$, let $\mathscr V_l$ be the completion of
$\{v\in\mathscr D_l:\mathcal G_l(v)<\infty\}$ in $\mathcal G_l$.
At fixed $\nu,l$, the axial derivative $il$ in $\nabla_l$ and the
weights in \eqref{engfr:graph} give
\[
 \|v\|_{H^1_0}+\|v\|_{\VelocitySpace_l}
       +\nu\|\nabla_l^2v\|_{\ForcingSpace_l}
 \le C_{\nu,l}\mathcal G_l(v),\qquad
 \|F_3\|_{6/5}\le\|r^{-1/2}\|_3\|r^{1/2}F_3\|_2 .
\]
Also $\|v\|_{\ForcingSpace_l}\le C_l\|v\|_{\VelocitySpace_l}$, since
$\|\Omega v_h\|_{L^2_\theta}\le\|\Omega^2v_h\|_{L^2_\theta}$ at each
radius. Thus $\mathscr V_l\hookrightarrow\ForcingSpace_l\hookrightarrow H^{-1}$. A graph Cauchy sequence
converges in $H^1_0$, and its Hessians converge in distributions on
the whole disk to the Hessian of the limit. The same argument applies
to the angular derivatives. The limit is solenoidal and has zero trace.
By \eqref{engfr:static} and Lemma~\ref{rw15:domain},
\[
 \|\mathcal A_t v\|_{\ForcingSpace_l}\lesssim\|B_t v\|_{\ForcingSpace_l}
 \le C_l\big(\|v\|_{\VelocitySpace_l}+\|\Phi\|_Z+
                         \nu\|\nabla_l^2v\|_{\ForcingSpace_l}\big).
\]
Hence $\mathcal A_t:\mathscr V_l\to\ForcingSpace_l$ extends by
continuity, and \eqref{engfr:increment} holds on $\mathscr V_l$ with
the same uniform constant.

\paragraph{Passage to a short time interval.}
Proposition~\ref{rw15:frozen} controls the same graph at every time, and
Lemma~\ref{rw15:domain} identifies the domain on which the difference in
Lemma~\ref{rw15:increment} acts. For $\sqrt\nu|t-u|\le d_0$, the operator
norm of this difference from $\mathcal G_l$ to $\ForcingSpace$ is at most $C e(d_0^{3/4}+d_0)$.
Since the coordinate coefficients are independent of $z$, this estimate
preserves each axial frequency. By Lemma~\ref{rw15:mult}, the
angular summation, including $n=0$, is done before this localization in time.

\begin{lemma}[Approximation of a frozen coordinate map]\label{node:frozen-approx}
At a fixed coordinate time, every admissible pair $(\CoordinateMap,a)$ of sufficiently
small energy can be approximated by smooth pairs $(\CoordinateMap_j,a)$ that fix the same wall and satisfy
a common bound in \eqref{engfr:static}, and whose diffusion and pressure
matrices converge uniformly to those of $(\CoordinateMap,a)$.
\end{lemma}
\begin{proof}
\emph{Step 1. Smoothing.} Let $\CoordinateMap=\PlanePoint-\eta$, and fix the scalar $a$ at the chosen time. We first
approximate the map in the norm
\[
 \|\eta\|_{\mathcal V}=\|\eta\|_{H_w^3(D)}+\|\Omega\eta\|_{H_w^3(D)} ,
\]
which is at most $Ce$ by Lemma~\ref{rw15:grad} and the bound on the coordinate energy.
Near the axis, we multiply by a radial interior cutoff and convolve
with a radial mollifier. The convolution commutes with rotations, and it is
uniformly bounded on \(L^2_w\). Indeed, for a kernel supported in
 \(|\PlanePoint-\PlanePoint'|\le h\), the weights at \(\PlanePoint\) and \(\PlanePoint'\) are comparable
 if \(r>2h\). For \(r\le2h\), by the Cauchy--Schwarz inequality with $\|w^{-1}\|_{L^2(r<3h)}\le Ch^{1+s}$ and a kernel of size $O(h^{-2})$, the
 convolution is bounded in the supremum norm by
 \(Ch^{s-1}\|wf\|_{L^2(r<3h)}\), and we have
 \(\|w\|_{L^2(r<2h)}\le Ch^{1-s}\). By approximation with smooth functions, we get
 the strong convergence. On the complementary collar, the weight is bounded.
We extend in the radial variable by a bounded $H^3$ extension, and we smooth
in $r$ and $\theta$, commuting with $\partial_\theta$.

\emph{Step 2. The wall condition.} Let $h_j$ be the wall
trace of the resulting smooth approximation. By the trace theorem, we have
\[
 \|h_j\|_{H^{5/2}(\partial D)}+
 \|\partial_\theta h_j\|_{H^{5/2}(\partial D)}\longrightarrow0 .
\]
We subtract the harmonic extension of $h_j$. By the Fourier series
$\sum_n r^{|n|}(h_j)_n e^{in\theta}$, its $H^3$ norm on the collar is bounded
by the first trace norm, and its first three derivatives are bounded on $r\le1/2$ by $C\|h_j\|_2$.
The same bounds hold for $\partial_\theta h_j$, and $w\in L^2(D)$.
Therefore, the corrected approximants $\eta_j$ vanish on the wall and converge in
$\mathcal V$.

\emph{Step 3. The matrices.} Let $B_j=I-D_{\PlanePoint}\eta_j$, $G_j=B_j^{-1}B_j^{-\mathsf T}$,
$J_j=(\det B_j)^{-1}$ and $H_j=(aJ_j)^{-1}\operatorname{diag}(G_j,1)$.
Their static bounds in~\eqref{engfr:static} follow from the same product
estimates for $\eta_j$. We decrease $e_*$ once to have a fixed
margin in the smallness conditions. The smooth maps then fix the wall,
are diffeomorphisms, and satisfy the frozen estimate with a common constant.
Only the static bounds are used in this step.
\end{proof}

\begin{lemma}[Regularity for a smooth frozen map]\label{node:frozen-smooth}
Fix $l\ne0$, $\nu>0$ and a smooth frozen pair satisfying
\eqref{engfr:static} with a sufficiently small constant.
Then every solution in $\mathscr D_l$ of the frozen resolvent equation with a smooth
force is smooth up to the circular wall and belongs to the weighted graph.
\end{lemma}
\begin{proof}
\emph{Step 1. Angular derivatives.} Let $G_j$ and $H_j$ be the metric and pressure matrices of the smooth pair, and let $D_j=a^{-1}\operatorname{diag}(G_j,1)$. The equations are
\[
 -\nu D_j:\nabla_l^2 v+H_j\nabla_l p
   =F-zv-ilWv+2(\PlanePoint\cdot v_h)e_3,\qquad \operatorname{div}_l v=0 .
\]
Since the coefficients differ from the identity by $O(e)$, by the Stokes regularity of Lemma~\ref{engaux:stokes}, the sum
$\nu\|\nabla_l^2 v\|_2+\|\nabla_l p\|_2$ is bounded by the $L^2$ norm of
the right-hand side. For the rotation $R_h$ of the disk by the angle $h$, let
$\widetilde R_h=\operatorname{diag}(R_h,1)$ and
$\mathcal U_h v(\PlanePoint)=\widetilde R_h^{-1}v(R_h\PlanePoint)$,
and on scalar fields we use $\mathcal U_h p=p\circ R_h$. Then
\[
 \operatorname{div}_l(\mathcal U_hv)=(\operatorname{div}_l v)\circ R_h,
 \qquad (\mathcal U_h v)|_{\partial D}=0,\qquad
 \nabla_l\mathcal U_hp=\mathcal U_h\nabla_lp .
\]
Let $\delta_h=(\mathcal U_h-I)/h$, and let $f$ denote the right-hand side
of the momentum equation. Let
$D_j^h=\widetilde R_h^{-1}(D_j\circ R_h)\widetilde R_h$, and define $H_j^h$
in the same way. Subtracting the original equation from the rotated one, we get
\begin{align*}
 -\nu D_j^h:\nabla_l^2\delta_hv+H_j^h\nabla_l\delta_hp
 &=\delta_h f+
    \nu\frac{D_j^h-D_j}{h}:\nabla_l^2v
     -\frac{H_j^h-H_j}{h}\nabla_l p .
\end{align*}
The two coefficient quotients are bounded by $C_j$ for $|h|\le1$, and
\[
 \|\delta_hf\|_2\le C_{z,l}\|v\|_{H^1}+\|\delta_hF\|_2 .
\]
By the Stokes estimate, $\delta_hv$ is bounded in $H^2$ and
$\nabla_l\delta_h p$ in $L^2$, uniformly in $h$ for fixed $j$, $\nu$, $l$ and $z$,
and we let $h\to0$. If the calculation is repeated $m$ times, the additional terms contain
only derivatives of the coefficients of order $i\ge1$ multiplied by angular derivatives of
$\nabla_l^2v$ or $\nabla_lp$ of order $m-i$. By induction, we obtain the angular
regularity.

\emph{Step 2. Interior derivatives.} We use cutoffs on nested disks.
On the plane, if $\operatorname{div}_l u=h$ and
$-\nu\Delta_l u+\nabla_l q=g$, then
\[
 \nu\|\nabla_l^2u\|_2+\|\nabla_l q\|_2
 \le C\big(\|g\|_2+\nu\|\nabla_l h\|_2\big).
\]
Indeed, the component of the Fourier transform $\widehat u$ parallel to $(\xi,l)$ is determined by
$\widehat h$, and the projection onto the orthogonal complement eliminates the pressure.
We apply this estimate to the localized difference quotients. For a cutoff
$\chi$, we have $\operatorname{div}_l(\chi v)=D_{\PlanePoint}\chi\cdot v_h$,
and all terms with derivatives of the cutoff contain at most one derivative of $v$ and no derivative of $p$
before the quotient is taken. These terms are bounded by
the interior estimate of the previous order, and the differences of the principal coefficients from the identity are of size $O(e)$. By iteration, we obtain the interior smoothness across the
axis.

\emph{Step 3. Normal derivatives.} On a wall collar, we use the polar frame $n=e_r$, $\tau=e_\theta$.
The first normal derivatives and all their angular derivatives are bounded by Step~1. Differentiating the divergence equation, we get
\[
 \partial_r^2v_r=-\partial_r\big[r^{-1}(v_r+\partial_\theta v_\theta)
                                          +ilv_3\big].
\]
Let $F_r$, $F_\theta$ and $F_z$ be the terms in the three momentum equations
that contain only tangential derivatives of the pressure and at most one normal
derivative of the velocity. The remaining equations are triangular:
\begin{align*}
 (H_j)_{rr}\partial_r p&=F_r+\nu(D_j)_{rr}\partial_r^2v_r,\\
 \nu(D_j)_{rr}\partial_r^2 v_i&=(H_j)_{ir}\partial_r p-F_i,
       \qquad i=\theta,z .
\end{align*}
Here we have $(H_j)_{rr},(D_j)_{rr}\ge c>0$. When these equations are differentiated in $r$, the
derivatives of the coefficients multiply terms that have already been estimated,
as in the induction of Lemma~\ref{rw23:high}. This proves the smoothness up
to the wall. Since
$\Omega^2 f=O(r)$ for every smooth Cartesian component $f$, the weights at the axis are integrable for these data, and
the regional estimates at $s=1/2$ apply to these solutions.
\end{proof}

\begin{lemma}[Boundary-line injectivity on the Stokes domain]\label{node:frozen-full-domain}
Fix $s=1/2$, $0<\nu\le\nu_0$ as in the flat estimates,
let $l\in\ell_0\mathbb Z\setminus\{0\}$ with $\nu l^2\le2$, and let
$z=-\gamma+i\omega$ belong to the common strip of
Proposition~\ref{rw15:frozen}. For a frozen coordinate pair of sufficiently
small energy, $z+\mathcal A_t:\mathscr D_l\to H_l$ is bijective, and,
for $F\in \ForcingSpace_l\cap H_l$, the ordinary resolvent satisfies
\[
 \mathcal G_l((z+\mathcal A_t)^{-1}F)\le C_{s,\ell_0}\|F\|_{\ForcingSpace_l}.
\]
The smallness threshold and the graph constant are independent of
$\nu,l,\omega$ and of the frozen time.
\end{lemma}
\begin{proof}
\emph{Step 1. Smooth pairs.} We choose smooth approximations that preserve the wall, as in Lemma~\ref{node:frozen-approx}.
By Lemma~\ref{node:frozen-smooth}, the solutions for these maps with
smooth forcing belong to the weighted graph. Let $A_j$ be the smooth projected operators. By
Lemma~\ref{rw15:domain}, for a large positive $\zeta$, we have
\[
 z+A_j=[I+(z-\zeta)(\zeta+A_j)^{-1}](\zeta+A_j),
\]
which is the product of an
isomorphism and the identity plus a compact operator. Thus, $z+A_j$ and $z+\mathcal A_t$ are Fredholm operators of
index zero. By Proposition~\ref{rw15:frozen}, a smooth kernel vector $v$ satisfies
$\mathcal G_l(v)=0$, and therefore $v=0$ by $l\ne0$. Thus, $z+A_j$ is
bijective. For smooth $F\in H_l$, let $v_j=(z+A_j)^{-1}F$. Then
\begin{align*}
 \mathcal G_l(v_j)&\le C_{s,\ell_0}\|F\|_{\ForcingSpace_l},&
 \|v_j\|_2&\le C_{\nu,l}\mathcal G_l(v_j),\\
 \|v_j\|_{H^2}&\le C_{\nu,l,z}\big(\|F\|_2+\|v_j\|_2\big).
\end{align*}
Here the last line follows from the relative Stokes bound of
Lemma~\ref{rw15:domain}. Its constant may depend on the fixed parameters,
but it is independent of $j$.

\emph{Step 2. The limit $j\to\infty$.} The coefficient matrices converge uniformly. Subtracting the two variational pressure equations, we get
$\|\Pi_{H_j}-\Pi_H\|_{L^2\to L^2}\le C\|H_j-H\|_\infty$,
so that $A_j\to\mathcal A_t$ in
$\mathcal L(\mathscr D_l,H_l)$ for the ordinary $H^2$ norm on the domain.
A subsequence converges weakly in $\mathscr D_l$ to a solution $v$ of
$(z+\mathcal A_t)v=F$. Smooth solenoidal forces are dense in $H_l$, since
we can apply the flat solenoidal projection to smooth approximants, using the
smooth Neumann problem for their pressures. Since the range of $z+\mathcal A_t$
is closed, it is all of $H_l$, and since the index vanishes, $z+\mathcal A_t$ is injective.

\emph{Step 3. The graph estimate.} The three terms of $\mathcal G_l(v_j)$ are bounded in
their weighted Hilbert spaces. On each annulus separated from the axis,
their weak limits agree in the sense of distributions with the corresponding
derivatives and the displacement of $v$. Exhausting $D\setminus\{0\}$ by such annuli
and using the weak lower semicontinuity of the norms, we obtain the estimate with the
same uniform constant. For $F\in \ForcingSpace_l\cap H_l$, we approximate in both
norms by smooth fields and apply the flat solenoidal projection, which is bounded
on both spaces by Lemma~\ref{rw15:domain}. Such an approximation in the
unprojected spaces is obtained by radial cutoffs near the axis and near the
wall, truncation of the angular Fourier series and smoothing on the remaining annulus;
the cutoffs commute with the angular derivatives in $\ForcingSpace_l$.
The ordinary inverse is continuous into $\mathscr D_l$ at fixed
parameters. The graph bound on differences therefore gives the stated
bound for the same ordinary solution.
\end{proof}

\paragraph{The inverse on the completed space.}
Let $\mathscr Y_l=\Pi_I\ForcingSpace_l$, a closed subspace by
Lemma~\ref{rw15:domain}. The same projection of the smooth approximants
above gives density of $\mathscr Y_l\cap H_l$ in $\mathscr Y_l$.
Consequently $R_z=(z+\mathcal A_t)^{-1}$ extends to a map
$\mathscr Y_l\to\mathscr V_l$ with the same graph bound.
The boundedness of $\mathcal A_t:\mathscr V_l\to\mathscr Y_l$ gives
$(z+\mathcal A_t)R_z f=f$ by passage to the limit.

To verify injectivity on this completion, suppose
$(z+\mathcal A_t)v=0$ and take $\zeta>0$ large as in
Lemma~\ref{rw15:domain}. Since $v\in H_l$, let
$u=(\zeta+\mathcal A_t)^{-1}(\zeta-z)v$ in the ordinary domain.
Then $d=v-u\in H^1_0$ is solenoidal and
\[
  \zeta d+B_t d+H_t\nabla_l p=0
\]
in distributions. Indeed the pressures of $v$ and $u$ are obtained
from $-q_{H_t}[B_t v]$ and $-q_{H_t}[B_t u]$, respectively, the first
by graph continuity and the second by the ordinary $L^2$ projection.
Set $M=H_t^{-1}$. By \eqref{engfr:static}, $M$ and $G(t)/a(t)$ are
uniformly positive and bounded in $W^{1,\infty}$. Testing with $Md$
eliminates the pressure and the real part of the axial transport.
Integration by parts in the diffusion gives
\[
 c\zeta\|d\|_2^2+c\nu\|\nabla_l d\|_2^2
 \le C\|d\|_2^2+C\nu\|\nabla_l d\|_2\|d\|_2 ,
\]
since the differentiated coefficients occur only in the last term.
Increasing $\zeta$ gives $d=0$. Thus $v$ lies in the ordinary domain
and vanishes by Lemma~\ref{node:frozen-full-domain}.
In particular, on the boundary line the resolvent identity
$R_z-R_{z'}=(z'-z)R_zR_{z'}$ and
$\mathscr V_l\hookrightarrow\mathscr Y_l$ give norm continuity
from $\mathscr Y_l$ to $\mathscr V_l$ at fixed $\nu,l$. This supplies
measurability for Plancherel's theorem. Only the bound on each $R_z$
is used uniformly in $\nu,l$.

For an arbitrary physical force $F\in\ForcingSpace_l$, the solution
is $R_z\Pi_{H_t}F$. The wall bounds in \eqref{engfr:frozen} also
pass to this solution. Indeed, on a fixed collar the graph controls
$H^2$ at fixed $\nu,l$. For smooth solutions Lemma~\ref{der:frozen-wall-trace}
gives
\[
 \Delta_l\Phi|_{r=1}
 =i\big(\partial_\theta\partial_r v_\theta+il\partial_r v_3\big)|_{r=1}.
\]
The right-hand side is a continuous trace into $H^{-1/2}(\partial D)$
for collar $H^2$ convergence, including weak convergence. Thus it
identifies the weak $H_l^{1/2}$ limit of the uniformly bounded traces
in the smooth coefficient approximation. The same argument applies
to $\partial_r v_h$. Passing next to the limit in the force by the
graph estimate gives both bounds, with the uniform projection constant
of Lemma~\ref{rw15:domain}.

\begin{lemma}[Causal inversion for frozen coefficients]\label{rw18:frozen}
Fix $l$ and $\nu$. Each of the following assumptions gives a causal frozen inverse.
In (ii) the inversion is on the ordinary Hilbert space with time
weight $e^{\gamma t}$. Its bounded extension to the weighted forcing
space is causal whenever the graph bound of
Lemma~\ref{node:frozen-full-domain} holds.
\begin{enumerate}[label=\textup{(\roman*)},leftmargin=*]
\item The inverse factors as $J(I+E)^{-1}$ on a weighted forcing
space, where $J$ is the flat causal inverse, $E=BJ$, $\|E\|<1$, and
$B$ is a time-local spatial coefficient or pressure operator.
\item Let $\gamma$ be admissible in Proposition~\ref{rw18:physicalplane}.
There is a path $G_\theta=-S+D_\theta$ on the common domain of
the nonnegative self-adjoint Stokes operator $S$ with compact resolvent,
continuous in the graph norm and starting from the flat $G_0$.
For every $\theta$ and $\Re z=-\gamma$ one has
$\ker(z-G_\theta)=\{0\}$, and, uniformly on the path,
\[
 \|D_\theta v\|\le d\|Sv\|+C_{\nu,l}\|v\|,\qquad d<1/4 .
\]
\end{enumerate}
\end{lemma}
\begin{proof}
In (i), $J$ and $E$ preserve the support in $[t_0,\infty)$. The functions with this support form a
closed subspace for the forcing norm, and every term of the convergent
Neumann series $J\sum_{k\ge0}(-E)^k$ preserves it.

For (ii), if $\Re z\ge-\gamma$ and $|z|\ge4(1+\gamma)$, by the spectral
calculus, we have
\[
 \|(z+S)^{-1}\|\le2/|z|,\qquad \|S(z+S)^{-1}\|\le2 .
\]
Indeed, $|z+s|\ge\max(|z|,s)/2$ for $s\ge0$. If $\Re z\ge0$, then $|z+s|\ge\max(|z|,s)$. If $\Re z<0$, then $|\Re z|\le\gamma\le|z|/4$ and $|\Im z|\ge|z|/2$, so that $|z+s|\ge|\Im z|\ge|z|/2\ge s/2$ for $s\le|z|$, and $|z+s|\ge s-\gamma\ge s/2\ge|z|/2$ for $s>|z|$.
Therefore, we have
\[
 \|D_\theta(z+S)^{-1}\|\le2d+2C_{\nu,l}/|z|<1
\]
for all sufficiently large $|z|$. At one such point $z_0$ the inverse
$(z_0-G_\theta)^{-1}$ is compact by the Neumann series. On the boundary
line the factorization
\[
 z-G_\theta=[I+(z-z_0)(z_0-G_\theta)^{-1}](z_0-G_\theta)
\]
and injectivity give surjectivity by the Fredholm alternative.
On a large right semicircle centered
at $-\gamma$ and closed by the boundary line, the resolvents are compact
and continuous in $\theta$. Their Riesz projection has rank zero at
$\theta=0$ by Proposition~\ref{rw18:physicalplane}, so that the rank is
zero along the path. Thus the closed half-plane belongs to the
resolvent set. The radius of the semicircle can depend on $\nu,l$
and is common to the entire path. The exterior bound and continuity
on the compact remainder justify the contour shift of
Lemma~\ref{rw18:inversion} for smooth compactly supported inputs.
Boundedness of the ordinary resolvent on the line at fixed parameters
and Plancherel then give causality on the ordinary time-weighted space.

For the actual coordinate path take $S=\nu S_l$ and
$G_\theta=-\mathcal A_{\theta t_*}$, $0\le\theta\le1$, at a fixed
freezing time $t_*$. We use $l\in\ell_0\mathbb Z\setminus\{0\}$,
$\nu L^2\le2$ and $0\le\gamma<1$ with
$\gamma\le\epsilon_1\sqrt{\nu L}$ in the common strip.
In Proposition~\ref{rw18:physicalplane} we may take $L_0=L$.
By
Lemma~\ref{node:frozen-full-domain}, the operators are injective on the boundary line on
the ordinary domain at every intervening time. The wall trace of
$\eta$ vanishes. By Poincar\'e's inequality, interpolation and
\eqref{seriesII:coef-size}, with $\delta\eta=\eta(t)-\eta(u)$,
\[
 \|D_{\PlanePoint}\delta\eta\|_\infty
 \lesssim\|\delta\eta\|_{H^{5/2}}
 \lesssim\|\delta\eta\|_{H^1}^{1/4}\|\delta\eta\|_{H^3}^{3/4}
 \lesssim e(\nu|t-u|)^{1/4}.
\]
The uniform $H^3$ bound holds at each time by weak lower
semicontinuity and continuity in $H^1$. Since $a$ is continuous,
the projection difference estimate in that proof gives continuity of
the projected operators in the graph norm. By Lemma~\ref{rw15:domain}, we have $d<1/4$ after
$e_*$ is decreased. The path starts at the flat operator, since the
initial map is the identity and $a(0)=1$.
For $q\in L^2(\mathbb R,e^{2\gamma t}\,dt;\mathscr Y_l)$ supported
in $[a_0,\infty)$, approximate by time-smooth, compactly supported
inputs in $(a_0,\infty)$ with values in $H_l\cap\mathscr Y_l$.
The graph bound on the line and Plancherel applied to each term of
\eqref{engfr:graph} give convergence of the responses in
$L^2(\mathbb R,e^{2\gamma t}\,dt;\mathscr V_l)$. The support property
passes to this limit. The constant of this last estimate uses only
the uniform graph bound and the equivalence of the sum of three
norms with their Euclidean sum.
\end{proof}

\subsection{Causality for the clamped scalar equation}
\label{engpc:sec}

We give a second proof of the causality of the boundary response without curvature in
Lemma~\ref{rw17:causal}. It suffices to prove that the wall moment does not vanish on the boundary line and to continue the scalar generator in the axial frequency.

We fix an angular order $N\ge1$ and $l=\sigma L$ with $\sigma=\pm1$.
For the potential of the nonaxisymmetric scalar equation, we take
\[
 dm=\MeasureDensity\,dr=r(N^2+L^2r^2)^{-1}dr,\quad k^2=N^2/r^2+L^2,\quad
 K=\MeasureDensity^{-1}\partial_r(\MeasureDensity\partial_r)-k^2 .
\]
The same proof covers
the axisymmetric scalar potential with $dm=r\,dr$, $N=1$ and
$K=\AxisPoloidalOp$. We write $U=1-r^2$ and $W=K\phi$, and we impose
the regularity at the axis and $\phi(1)=\phi'(1)=0$. The homogeneous
pencil is
\begin{equation}
 (z+ilU-\nu K)K\phi=0.\label{engpc:pencil}
\end{equation}

\begin{lemma}[Generator for a clamped scalar potential]\label{rw18:scalarbox}
For either radial operator $K$ above and fixed $L$ and $N$, the clamped pencil
\eqref{engpc:pencil} defines a generator $G_L$ with compact resolvent in
the sector of angular order $N$ of $H_0^1(D)$, and its eigenvalues satisfy
\[
             \Re z\le1-\nu L^2,\qquad |\Im z|\le L+1 .
\]
\end{lemma}
\begin{proof}
\emph{Step 1. The function spaces.} For fixed $L$ and $N$, the energy space is the sector of angular order $N$ of
$H^1_0(D)$ with the inner product
\[
 E_L(v,h)=\int(v'\bar h'+k^2v\bar h)dm.
\]
The form domain $V$ is the clamped sector of $H^2_0(D)$. On compact subintervals of
$L\in(0,\infty)$, the mass densities are comparable to $r$, and the
difference between $K$ and the scalar modal Laplacian is a bounded
multiple of $\partial_r$ plus a bounded potential; the radial drift
coefficient $-2L^2r/(N^2+L^2r^2)$ extends to a smooth radial vector
field. By the Dirichlet elliptic estimate, $\|Kv\|_{L^2(dm)}+\|v\|_{E_L}$ is equivalent to the
$H^2(D)$ norm on $V$, with constants
that may depend on $N$, $\nu$ and the compact interval. Thus,
all test spaces along the homotopy have the same domains.

\emph{Step 2. The generator.} Taking the inner product of \eqref{engpc:pencil} with $-h$, we get
\[
 z E_L(v,h)+\nu(Kv,Kh)_m-il(UKv,h)_m=0,\qquad h\in V.
\]
Both boundary terms in the integration by parts of the fourth-order term vanish by
$h(1)=h'(1)=0$. The transport form extends boundedly to the energy
space by
\[
 (UKv,h)_m=-\int U(v'\bar h'+k^2 v\bar h)dm
              -\int U'v'\bar h\,dm .
\]
Thus, the spatial part $-G_L$ of the form is the sum of the positive self-adjoint
operator associated with the clamped diffusion and a bounded operator
on the energy space. It has compact resolvent, since $V$ embeds
compactly in the energy space. The boundary conditions are
incorporated in the generator even for data whose initial $W$ has no
wall trace.

\emph{Step 3. The eigenvalues.} Let $E=E_L(v,v)$. By $(Kv,v)_m=-E$, $\|v\|_m\le E^{1/2}/L$ and the Cauchy--Schwarz inequality, we have
\[
 E=|(Kv,v)_m|\le\|Kv\|_m\sqrt E/L,\qquad
 2L\|v'\|_m\|v\|_m\le E .
\]
In particular, $\|Kv\|_m^2\ge L^2E$. By $0\le U\le1$ and $|U'|=2r\le2$, the first integral in $(UKv,v)_m$ is real with absolute value at
most $E$, and the second is bounded by $2\|v'\|_m\|v\|_m\le E/L$. For an eigenvector $v$ of $G_L$, taking $h=v$ in the form, we get
\[
 zE=il(UKv,v)_m-\nu\|Kv\|_m^2,\qquad
 \Re z\le1-\nu L^2,\qquad |\Im z|\le L+1 .
\]
\end{proof}

\begin{lemma}[Half-plane exclusion for the clamped scalar pencil]\label{rw18:scalarplane}
Fix $N$ and $\sigma$, a target value $L>0$, and $0\le\gamma<1$ in its admissible
strip. If $L<L_*=\sqrt{2/\nu}$, suppose that, on $\Re z=-\gamma$ and for every
real $L'\in[L,L_*]$, the regular Dirichlet inverse for the vorticity exists and
the solution with unit wall value has a nonzero potential slope. Then
\[
                 \{z:\Re z\ge-\gamma\}\subset\rho(G_L).
\]
If $L\ge L_*$, the conclusion follows directly from Lemma~\ref{rw18:scalarbox}.
\end{lemma}
\begin{proof}
\emph{Step 1. Injectivity on the boundary line.} Suppose $L<L_*$
and use the two hypotheses along $[L,L_*]$. In the application
$L\ge\ell_0$ the width $\epsilon\sqrt{\nu L'}$ is nondecreasing, so
the scalar estimates apply on the same line throughout the interval.
Let $v$ be a form eigenvector, so that
$W=Kv\in L^2(dm)$. The second-order equation for $W$ is regular up to the
outer endpoint, while at the axis its singular solution has the leading
term $r^{-N}$ and does not belong to this space. Thus, the regular scalar
solution of $(z+ilU-\nu K)W=0$ is determined by $W(1)$. If $W(1)\ne0$, then $W/W(1)$ is the
solution with unit wall value, whose potential has a nonzero slope by the scalar moment estimate, which contradicts $v'(1)=0$. Therefore, $W(1)=0$ and $W=0$,
and the elliptic uniqueness gives $v=0$. This argument uses only the
regular Dirichlet scalar inverse and the scalar moment on that line.

\emph{Step 2. Continuation in $L$.} The forms $E_L$, $(K\cdot,K\cdot)_m$ and the transport form are
continuous in norm on the fixed spaces along this compact interval.
The real part of the form at $z=2$ dominates
$E+\nu\|Kv\|_m^2$, so that, by the coercive form inverse and the compact embedding,
$(2-G_L)^{-1}$ is continuous in norm on the fixed energy space.
We consider the rectangle $[-\gamma,2]+i[-L_*-2,L_*+2]$. By the eigenvalue bounds, Step~1 and the compactness of the resolvent, its boundary
belongs to the resolvent set throughout the path.
The associated Riesz projection varies continuously and has finite rank. Therefore, its rank is constant, and it equals zero at
$L_*$ by the bound on the real part. This proves
$\{\Re z\ge-\gamma\}\subset\rho(G_L)$ at the target value $L$.
For $L\ge L_*$, the bound is direct by $\gamma<1$.
The generator is continued separately for each $N$, which suffices to prove that the solution vanishes before the forcing is applied. For the sum over the modes, we use the uniform resolvent estimates on the original Fourier line.
\end{proof}

\begin{corollary}[Causality of a prescribed scalar slope]\label{rw18:scalarslope}
For fixed parameters as in Lemma~\ref{rw18:scalarplane}, the transfer from
a prescribed potential slope to $W=K\phi$ is analytic, with at most
polynomial growth in $L^2(dm)$, on $\Re z\ge-\gamma$. The response to a smooth slope
supported in $[a,b]\subset(0,\infty)$ vanishes before $a$.
\end{corollary}
\begin{proof}
\emph{Step 1. The transfer function.} We choose a fixed
smooth collar function $g$ with $g(1)=0$ and $g'(1)=1$, and let
$\phi=g+v$ with $v$ clamped. Put $f_z=(z+ilU-\nu K)Kg$.
The equation for $v$ has volume source $-f_z$. Pairing with $-h$
as in Lemma~\ref{rw18:scalarbox}, we obtain
\[
 (z-G_L)v=b_z,\qquad E_L(b_z,h)=(f_z,h)_m .
\]
The representative $b_z$ is affine in $z$ with energy norm at most
$C_{\nu,l,N}(1+|z|)$.
We write $G_L=-S+B$ with $S$ positive self-adjoint and $B$
bounded. For $|z|$ sufficiently large, we have
\[
 \|(z+S)^{-1}\|\lesssim |z|^{-1},\qquad
 \|S(z+S)^{-1}\|\lesssim1,
\]
and the Neumann series in $B(z+S)^{-1}$
converges. On the bounded remainder of the half-plane $\Re z\ge-\gamma$, the resolvent is analytic. Therefore, the resolvent and the graph of $S$ have polynomial bounds for fixed parameters.
In particular, the transfer $K\phi$ of a prescribed slope is analytic with
at most polynomial growth in $L^2(dm)$, since
$\nu\|Kv\|_m^2=\|S^{1/2}v\|_{E_L}^2$.

\emph{Step 2. Causality.} For a smooth slope supported in $[a,b]\subset(0,\infty)$, the Laplace
transform decays to all orders on vertical lines, with the additional
factor $e^{-a\Re z}$ on the right. Moving the inversion contour to the right, we see
that the boundary response vanishes before $a$, as a distribution with values in $L^2(dm)$.
On the final line the transfer is the unit Dirichlet layer divided
by its potential slope. For $L<L_*$ this follows from the hypotheses.
For $L\ge L_*$ the Dirichlet vorticity form is coercive since
$\nu L^2-\gamma>0$, and a zero slope would give a nonzero clamped
eigenvector, excluded by Lemma~\ref{rw18:scalarbox}. In the parameter
range of Section~\ref{engt:section}, its weighted bounds and the density
of smooth slopes supported in positive times give causality for the
weighted response. This argument
does not require a quantitative bound on the coupled wall determinant away from the Fourier
line.
\end{proof}

\section[High axial frequencies]{Weighted propagation at high axial frequency}
\label{enghw:section}
At high axial frequencies, the axial diffusion controls the shear production in the velocity energy. We first bound the swirl by this energy estimate, and then recover the poloidal component from its wall moment.

Let $L=|l|$, $\mu=\nu L^2\ge2$, $U=1-r^2$ and $1/2\le s<1$.
In this section, we write $\VelocitySpace=\VelocitySpace_{s,l}$ and $\ForcingSpace=\ForcingSpace_{s,l}$ for the velocity and forcing spaces, and we use the natural pressure projection
$P_l$ defined in \eqref{engfr:neumann}. For tensors of spatial derivatives, the weights in $\VelocitySpace$ and $\ForcingSpace$ act on the velocity index. We write $\|g\|_{p,B}=\|e^{\gamma t}g\|_{L^p_t B}$ with
$0\le\gamma\le c_s\mu$. On the disk, we consider the coordinate equation
\begin{align}
 \partial_t V+ilUV-2(\PlanePoint_h\cdot V_h)e_3
 -\nu a^{-1}(G:D_{\PlanePoint}^2-L^2)V+C\nabla_l p&=F,
 \quad C=(aJ)^{-1}\operatorname{diag}(G,1),\label{enghw:system}\\
 \operatorname{div}_l V=0,\qquad V|_{r=1}&=0.\nonumber
\end{align}
Here $\PlanePoint_h$ denotes the horizontal position, and the time norms may be taken
on any finite interval $[0,T]$.

\begin{proposition}[High axial frequencies in the moving coordinates]\label{rw16:main}
For each $1/2\le s<1$ there are $\nu_0(s)\le1$, $c_s>0$, $e_s>0$ and $C_s<\infty$ with the following property. Let
\[
 0<\nu\le\nu_0(s),\qquad \mu=\nu L^2\ge2,\qquad
 0\le\gamma\le c_s\mu .
\]
Let $V(0)\in H_l^2\cap H_0^1$ be solenoidal and $\|F\|_{2,\ForcingSpace}<\infty$.
Suppose that the coefficient differences $G/a-I$, $1/a-1$ and $C-I$, together with
their first angular derivatives, have uniform $L^\infty$ norms at most
$e_s$. The coefficients may depend measurably on $t$ and $\PlanePoint_h$ and are independent of the axial variable. Then \eqref{enghw:system} has a unique solution in the class given by the following bounds,
\begin{align}
 \sqrt\nu\|\nabla_l V\|_{\infty,\ForcingSpace}
 +\nu\|\nabla_l^2V\|_{2,\ForcingSpace}
 +\|\nabla_l p\|_{2,\ForcingSpace}
 &\le C_s\big(\sqrt\nu\|V(0)\|_{H_l^2}+\|F\|_{2,\ForcingSpace}\big),
 \label{enghw:estimate}\\
 \|V\|_{\infty,\VelocitySpace}+\sqrt\nu\|\nabla_lV\|_{2,\VelocitySpace}
 &\le C_s\big(\|V(0)\|_{H_l^2}+\nu^{-1/2}\|F\|_{2,\ForcingSpace}\big).
 \label{enghw:target}
\end{align}
In particular, $\gamma=2\epsilon\sqrt\nu$ is admissible for a sufficiently
small fixed $\epsilon$, since $\sqrt\nu\le\mu$ for $\nu\le1$. The constants are uniform in $T,\nu,L$ and the angular spectrum for fixed $s$. In the disk estimates below we can take the lower frequency bound to be $1$, since $L\ge\sqrt{2/\nu}\ge1$.
\end{proposition}

\subsection{Velocity energy and swirl for flat coefficients}
We first derive the estimates for the flat coefficients $G=C=I$ and $a=1$. For a polar Fourier mode of order $n$, let
$N=|n|$, $\kappa^2=N^2+L^2r^2$, $k=\kappa/r$,
$\vartheta=L^2r^2/\kappa^2$ and $D_k=(\partial_r,k)$, and let $\|\cdot\|_s$
denote the norm of $L^2(r^{1-2s}dr)$. We set $\Phi=-irV_r$,
$\omega=(lrV_\theta-nV_3)/\kappa^2$ and $Q=T\Phi$, where
$T=\partial_r^2+(1-2\vartheta)r^{-1}\partial_r-k^2$,
$S=\partial_r^2+(1+2\vartheta)r^{-1}\partial_r-k^2$.
In terms of the potential and the swirl, the three velocity components are
\[
 (V_r,V_\theta,V_3)=
 \left(i\Phi/r,-n\Phi'/\kappa^2+lr\omega,-lr\Phi'/\kappa^2-n\omega\right).
\]
Let $\mathcal L=\partial_t+ilU$. Taking the combination $(lr,-n)$ of the tangential momentum equations, we eliminate the pressure from the swirl equation. Differentiating the orthogonal combination $(n,lr)$ and subtracting the radial momentum equation, we obtain the poloidal equation. The resulting system is
\begin{align}
 (\mathcal L-\nu T)Q+4in^2l\kappa^{-2}\Phi+2\nu nlT\omega
 &=-F_1'-F_2,\nonumber\\
 (\mathcal L-\nu S)\omega-2\nu nl\kappa^{-4}Q
       +2in\kappa^{-2}\Phi&=\chi,\label{enghw:modes}\\
 F_1=nF_\theta+lrF_3,\quad F_2&=(1-2\vartheta)F_1/r-ir k^2F_r,
 \quad \chi=(lrF_\theta-nF_3)/\kappa^2.\nonumber
\end{align}
Here $\Phi(1)=\Phi'(1)=\omega(1)=0$. For $N\ge1$, we set
$K=\|(F_1,k^{-1}F_2,Lr\kappa\chi)\|_s$, $\mathcal K=\|e^{\gamma t}K\|_{L^2(0,T)}$ and
$A_n=\|V_n(0)\|_{H_l^2}+\nu^{-1/2}\mathcal K$.

\begin{lemma}[Physical energy with scalar forcing]\label{rw16:coarse}
For $N\ge1$, we have $K\le C\|F_n\|_{\ForcingSpace}$, and the solution in the regular
Cartesian branch satisfies
\begin{equation}
 \|\nabla_lV\|_{2,L^2}
 \lesssim_s\nu^{-1/2}\|V(0)\|_2+
 \frac{\|e^{\gamma t}K\|_{L^2_t}}{\nu L^{1+s}N^{1-s}} .
 \label{enghw:coarse}
\end{equation}
\end{lemma}
\begin{proof}
\emph{Step 1. The forcing.} Writing the horizontal Cartesian components in their two circular
polarizations, of angular orders $n\pm1$, we get
$K\le C\|F_n\|_{\ForcingSpace}$, where the term of order zero in $\ForcingSpace$ controls the Cartesian component of angular order zero when $N=1$.
Let $(\ ,\ )_*$ be the inner product of $L^2(r\,dr)$, and let
$b=r^{-1}-2L^2r/\kappa^2=(1-2\vartheta)/r$. By the velocity reconstruction, we have $F\cdot\overline V=-ir^{-1}F_r\overline\Phi-F_1\overline{\Phi'}/\kappa^2+\kappa\chi\,\overline{\kappa\omega}$. Since $\kappa^2/r=rk^2$ and $(r/\kappa^2)'=br/\kappa^2$, integrating by parts, we get
\begin{align*}
 (F,V)_*
 &=(-ir^{-1}F_r,\Phi)_*-(F_1,\Phi'/\kappa^2)_*
                    +(\kappa\chi,\kappa\omega)_*\\
 &=(F_1'+F_2,\Phi/\kappa^2)_*+(\kappa\chi,\kappa\omega)_* ,
\end{align*}
where we used $F_2=bF_1-irk^2F_r$. The endpoint terms vanish by
$\Phi(1)=0$ and by the regularity at the axis.
The product with $F_1'$ is understood through this integration by
parts, so that only $F_1$ itself enters the estimate. Since $|b|\le k$, we obtain
\begin{align*}
 |(F_1'+F_2,\Phi/\kappa^2)_*|
 &\lesssim K\sup_{0<r<1}\frac{r^s}{\kappa}
                     \|D_k\Phi/\kappa\|_*,\\
 |(\kappa\chi,\kappa\omega)_*|
 &\le L^{-1}K\sup_{0<r<1}\frac{r^s}{\kappa}\|k\kappa\omega\|_* .
\end{align*}

\emph{Step 2. The two factors.} For the first term, taking the inner product of $T\Phi=Q$ with $-\Phi$ in $L^2(r\kappa^{-2}dr)$ and using $\|\Phi/\kappa\|_*\le L^{-1}\|D_k\Phi/\kappa\|_*$, we get
\[
 \|D_k\Phi/\kappa\|_*^2
 =-\Re(Q/\kappa,\Phi/\kappa)_*
 \le L^{-1}\|Q/\kappa\|_*\|D_k\Phi/\kappa\|_* .
\]
By the curl identity
\[
 Q=lr(\operatorname{curl}_lV)_\theta-
n(\operatorname{curl}_lV)_3+2nl\omega
\]
and $\kappa|\omega|\le |V|$, we have
$\|Q/\kappa\|_*\lesssim\|\nabla_lV\|_*$, and therefore $\|D_k\Phi/\kappa\|_*\lesssim L^{-1}\|\nabla_lV\|_*$.
For the second term, we use the angular derivative of the axial component:
\[
 |k\kappa\omega|=|lV_\theta-nV_3/r|
 \le L|V_\theta|+|\partial_\theta V_3|/r .
\]
Let $\ScaledRadius=Lr/N$. Combining these estimates, we obtain
\[
 \frac{r^s}{\kappa}=L^{-s}N^{s-1}\frac{\ScaledRadius^s}{\sqrt{1+\ScaledRadius^2}},
 \qquad |(F,V)_*|\lesssim L^{-1-s}N^{s-1}K\|\nabla_lV\|_* .
\]
This includes the case $N=1$, where a horizontal Cartesian component may have angular order zero.

\emph{Step 3. The energy estimate.} Since $\mu\ge2$, the shear production satisfies
\[
 \Big|2\Re\int_D(\PlanePoint\cdot V_h)\overline{V_3}\Big|\le\|V\|_2^2\le L^{-2}\|\nabla_lV\|_2^2\le\tfrac\nu2\|\nabla_lV\|_2^2 .
\]
Taking the $L^2$ inner product of the equation with $e^{2\gamma t}V$, and using $\gamma\|V\|_2^2\le(\nu/8)\|\nabla_lV\|_2^2$ for $\gamma\le\mu/8$ and Young's inequality, we obtain
\[
 \tfrac12(e^{2\gamma t}\|V\|_2^2)'
 +\tfrac{\nu}{4}e^{2\gamma t}\|\nabla_lV\|_2^2
 \le \frac{C_s e^{2\gamma t} K^2}{\nu L^{2+2s}N^{2-2s}}.
\]
Integrating in time, we obtain \eqref{enghw:coarse}.
\end{proof}

\begin{lemma}[Coercivity for the conjugated swirl operator]\label{rw16:coercive}
Let $N\ge1$, and use the measure $r^bdr$ with $\beta=1-s$ and $b=1+2\beta$.
Let $u=\kappa\omega$ and $v=\vartheta(2-\vartheta)/r^2$, and define
\begin{align*}
 H&=-\kappa S\kappa^{-1}=-\partial_r^2-r^{-1}\partial_r+k^2+v,\\
 B&=H-2\beta r^{-1}\partial_r,\qquad
 E=\|u'\|_b^2+\|\sqrt{k^2+v}\,u\|_b^2 .
\end{align*}
Then, on the regular Dirichlet branch, $\Re(Hu,u)_b\ge E/2$ and
\[
 \Re(Hu,Bu)_b\ge c_s\|Hu\|_b^2-C_sL^2E,\qquad
 \|Bu\|_b\lesssim_s\|Hu\|_b+L\sqrt E.
\]
\end{lemma}
\begin{proof}
\emph{Step 1. The first inequality.} Let $d_0=\kappa'/\kappa=L^2r/\kappa^2=\vartheta/r$. By a direct computation, we have
\begin{align*}
 (\kappa^{-1}u)'&=\kappa^{-1}(u'-d_0u),\\
 (\kappa^{-1}u)''&=\kappa^{-1}\{u''-2d_0u'+(d_0^2-d_0')u\},\\
 d_0'+d_0/r+d_0^2&=\vartheta(2-\vartheta)/r^2,
 \qquad r\vartheta'=2\vartheta(1-\vartheta).
\end{align*}
Substituting these identities into $S$, we get the formula for $H$, and we have $B=-r^{-b}(r^b\partial_r)'+k^2+v$.
Since $u(1)=0$ and $u=O(r^N)$ at the axis, integrating by parts, we obtain
\begin{align*}
 \Re(Hu,u)_b
 &=E+\beta\int_0^1r^{b-1}(|u|^2)'\,dr
 =E-2\beta^2\|u/r\|_b^2\ge E/2,
\end{align*}
where we used $\|u/r\|_b^2\le\|ku\|_b^2\le E$ and $0<\beta\le1/2$.

\emph{Step 2. The operators without $L^2+v$.} Let $H_0=H-L^2-v$ and $B_0=B-L^2-v$, and let $u=r^sf(\LogRadius)$ with $\LogRadius=\log r$.
For $a_N=N^2-s^2$ and $b_N=N^2-1+\beta^2$, we have
\begin{align*}
 r^{2-s} H_0u&=-f''-2sf'+a_N f,&
 r^{2-s} B_0u&=-f''-2f'+b_N f.
\end{align*}
We have $f(0)=0$ by the wall condition, and $f$ vanishes at $-\infty$ by the regularity at the axis. Integrating by parts on $(-\infty,0)$, we get
\[
 \Re(H_0u,B_0u)_b=\int_{-\infty}^0
 (|f''|^2+(a_N+b_N+4s)|f'|^2+a_N b_N|f|^2)\,d\LogRadius+(1+s)|f'(0)|^2 .
\]
To check uniformity in the radial derivatives and in $N$, define
$\mathcal A_{\tau,\alpha}f=-f''-2\tau f'+\alpha f$. The power of $r$ in the transformed squared norm is $b+2s-3=0$. On $(-\infty,0)$ we have
\[
 \|\mathcal A_{\tau,\alpha}f\|_2^2
 =\|f''\|_2^2+(2\alpha+4\tau^2)\|f'\|_2^2
   +\alpha^2\|f\|_2^2+2\tau|f'(0)|^2 .
\]
For $(\tau,\alpha)=(s,a_N),(1,b_N)$ these are precisely the squared norms of $H_0u$ and $B_0u$. Since
\[
 \frac{\beta}{2-\beta}
 =\frac{b_1}{a_1}\le\frac{b_N}{a_N}
 =1-\frac{2s(1-s)}{N^2-s^2}\le1 ,
\]
comparison of the four coefficients gives
\[
 \Re(H_0u,B_0u)_b\ge c_s\big(\|H_0u\|_b^2+\|B_0u\|_b^2\big),\qquad \|B_0u\|_b\lesssim_s\|H_0u\|_b .
\]

\emph{Step 3. Conclusion.} Let $g=(L^2+v)u$, so that $Hu=H_0u+g$ and $Bu=B_0u+g$. By $v=L^2(2-\vartheta)/\kappa^2\le2L^2$ and $L^2\|u\|_b^2\le E$, we have
\[
 \|g\|_b^2\le9L^4\|u\|_b^2\le9L^2E .
\]
Therefore, we have
\begin{align*}
 \Re(Hu,Bu)_b&\ge\Re(H_0u,B_0u)_b-3L\sqrt E\big(\|H_0u\|_b+\|B_0u\|_b\big)\ge c_s\|Hu\|_b^2-C_sL^2E,\\
 \|Bu\|_b&\le\|B_0u\|_b+3L\sqrt E\lesssim_s\|Hu\|_b+L\sqrt E .
\end{align*}
This completes the proof of the lemma.
\end{proof}

\begin{lemma}[Forced nonaxisymmetric swirl]\label{rw16:swirl}
Let $(\mathcal L-\nu S)\omega=b_\omega$ with $N\ge1$ and $\omega(1)=0$.
Then
\[
 \|Lr\kappa D_k\omega\|_{\infty,s}
 +\sqrt\nu\|Lr\kappa S\omega\|_{2,s}
 \lesssim_s \|Lr\kappa D_k\omega(0)\|_s+
        \nu^{-1/2}\|Lr\kappa b_\omega\|_{2,s}.
\]
For the swirl equation in \eqref{enghw:modes}, the left-hand side is
bounded by $C_s A_n$.
\end{lemma}
\begin{proof}
\emph{Step 1. The weighted energy.} Let $u=\kappa\omega$, let $H$, $B$ and $E$ be as in Lemma~\ref{rw16:coercive}, and let
$\mathcal E=E+M_sL^2\|u\|_b^2$. We take the inner product of $(\mathcal L+\nu H)u=\kappa b_\omega$ with $Bu+M_sL^2u$ in $L^2(r^bdr)$. Since $U|u'|^2$ and $U(k^2+v+M_sL^2)|u|^2$ are real, we have
\begin{align*}
 \Re(ilUu,Bu+M_sL^2u)_b
 &=\Re\!\int_0^1 il(Uu)'\overline{u'}\,r^bdr
 =\Re\!\int_0^1 ilU'u\overline{u'}\,r^bdr,\\
 |\Re(ilUu,Bu+M_sL^2u)_b|
 &\le 2L\|u\|_b\|u'\|_b
 \le L^2\|u\|_b^2+\|u'\|_b^2\le E .
\end{align*}
By Lemma~\ref{rw16:coercive} and Young's inequality, for every small
$\eta>0$, we have
\begin{align*}
 \tfrac12\mathcal E'+(c_s-\eta)\nu\|Hu\|_b^2
 +\bigl(\tfrac12M_s-C_s-\eta\bigr)\mu E
 &\le E+C_{s,M_s,\eta}\nu^{-1}\|\kappa b_\omega\|_b^2 .
\end{align*}
We take $\eta<c_s/2$ and then $M_s$ with $M_s/2-C_s-\eta\ge2$.
Since $\mu\ge2$ and $\mathcal E\le(1+M_s)E$, we have $E\le\mu E/2$ and $\gamma\mathcal E\le\mu E/4$ for
$\gamma(1+M_s)\le\mu/4$. Therefore, we obtain
\[
 (e^{2\gamma t}\mathcal E)'
 +c_s e^{2\gamma t}\bigl(\nu\|Hu\|_b^2+\mu E\bigr)
 \le C_s\nu^{-1}e^{2\gamma t}\|\kappa b_\omega\|_b^2 .
\]
We integrate in time and multiply by $L^2$. Since $|\kappa'/\kappa|\le k$, we have
$E^{1/2}\asymp\|\kappa D_k\omega\|_b$, and the first estimate follows.

\emph{Step 2. The coupling terms.} In \eqref{enghw:modes}, we have $b_\omega=\chi+2\nu nl\kappa^{-4}Q-2in\kappa^{-2}\Phi$. As in the proof of Lemma~\ref{rw16:coarse}, we have $|Q|/\kappa\lesssim|\nabla_l V|$ and
$|\Phi|\le r|V|$. Let $\ScaledRadius=Lr/N$.
For the shear term and for the viscous term, the multipliers in the
unweighted radial norm satisfy
\begin{align*}
 \frac{Nr^{2-s}}{\kappa}
 &\le\min\{r^{2-s},(N/L)r^{1-s}\}
 \le\min\{1,N/L\}\le (N/L)^{1-s},\\
 \frac{NL^2r^{1-s}}{\kappa^2}
 &=L^{1+s}N^{-s}\frac{\ScaledRadius^{1-s}}{1+\ScaledRadius^2}
 \le L^{1+s}N^{-s}.
\end{align*}
We multiply the first bound by $L|V|$ and the second by
$\nu|Q|/\kappa$. Integrating in $r$, we obtain
\[
 \|NLr\kappa^{-1}\Phi\|_s\lesssim(N/L)^{1-s}\|\nabla_lV\|_2,
 \qquad
 \|\nu NL^2r\kappa^{-3}Q\|_s
 \lesssim\nu L^{1+s}N^{-s}\|\nabla_lV\|_2 .
\]
By Lemma~\ref{rw16:coarse}, the contributions of $\mathcal K$ to these two terms, multiplied by $\nu^{-1/2}$, are bounded by
\[
 C_s\nu^{-1/2}\Big(\frac{(N/L)^{1-s}}{\nu L^{1+s}N^{1-s}}+\frac{\nu L^{1+s}N^{-s}}{\nu L^{1+s}N^{1-s}}\Big)\mathcal K
 =C_s\nu^{-1/2}(\mu^{-1}+N^{-1})\mathcal K .
\]
For the contributions of the initial data, we use
\[
 \nu^{-1}(N/L)^{1-s}\lesssim L^2+N^2,\qquad L^{1+s}N^{-s}\le L^2 .
\]
Indeed, $\nu^{-1}\le L^2/2$ and $x^{1-s}\le1+x^2$ for $x\ge0$. For $j=n,n\pm1$ we have $N^2\le 2(1+j^2)$. Applying this inequality to the three Cartesian polarizations gives
\[
 (L^2+N^2)\|V_n(0)\|_2
 \lesssim \|(L^2,1,\partial_\theta^2)V_n(0)\|_2
 \lesssim\|V_n(0)\|_{H_l^2}.
\]
The last inequality uses $\partial_\theta=\PlanePoint^\perp\cdot D_{\PlanePoint}$ on the unit disk. Thus these contributions are bounded by $C_sA_n$, including the spin $j=0$.

\emph{Step 3. The initial value.} It remains to prove that
\[
 \|Q(0)\|_s+\|Lr\kappa D_k\omega(0)\|_s\lesssim_s\|V_n(0)\|_{H_l^2}.
\]
Write $V=V_n(0)$ and $u=\kappa\omega$. By the curl identity in
Lemma~\ref{rw16:coarse}, $\kappa|\omega|\le |V|$ and
$|n(\operatorname{curl}_lV)_3|\le r|D_{\PlanePoint}(\operatorname{curl}_lV)_3|$,
\[
 |Q|\le Lr|\operatorname{curl}_l V|
       +r|D_{\PlanePoint}(\operatorname{curl}_lV)_3|+2L|V| .
\]
Since $u=(lr/\kappa)V_\theta-(n/\kappa)V_3$, the coefficients of
$u$ and their $r\partial_r$ derivatives are uniformly bounded.
Using $r|\kappa'|\le\kappa$ and $|nV_3|\le r|D_{\PlanePoint}V_3|$ gives
\begin{align*}
 Lr\kappa|\omega'|&\le Lr|u'|+L|u|
       \lesssim Lr|D_{\PlanePoint}V|+L|V|,\\
 Lr\kappa k|\omega|&=L|lrV_\theta-nV_3|
       \le L^2r|V|+Lr|D_{\PlanePoint}V_3|.
\end{align*}
Now $r^{1-s}\le1$, and \eqref{engfr:hardy} on the Cartesian
components gives $\|r^{-s}LV\|_2\lesssim_s\|LV\|_{H_h^1}$.
This proves the initial estimate, including the angular orders $n=\pm1$.
\end{proof}

\subsection{The wall moment for the poloidal equation}
Let $m=r/\kappa^2$ if $N\ge1$ and $m=1/r$ if $N=0$, so that
$T=m^{-1}(m\partial_r)'-k^2$ in both cases. We normalize the positive
regular solution of $Th=0$ by $\int mh^2dr=1$. By Green's identity, we have
$(Q,h)_m=(\partial_tQ,h)_m=0$. Let $d=1/4$, let $v_0=1$ on $[d,1]$, and let
\[
 v_0=\frac{\kappa^2(r)}{\kappa^2(d)}(r/d)^{-2s}\quad(N\ge1),\qquad
 v_0=(r/d)^{2-2s}\quad(N=0)
 \qquad(0<r<d).
\]
The normalization depends on the mode. Put
\[
 \lambda_{N,L}=
 \begin{cases}
 d^{2s}/\kappa^2(d),&N\ge1,\\
 d^{2s-2},&N=0.
 \end{cases}
\]
For $r<d$ we have $v_0m=\lambda_{N,L}r^{1-2s}$. For $d\le r\le1$,
\[
 (r/d)^{2s-2}\le
 \frac{v_0m}{\lambda_{N,L}r^{1-2s}}
 \le (r/d)^{2s},
\]
since $1\le\kappa^2(r)/\kappa^2(d)\le(r/d)^2$ for $N\ge1$, and the lower bound is an equality for $N=0$. Thus the equivalence constants are uniform after dividing the squared energy and its source by the same $\lambda_{N,L}$. All inner products in the next three lemmas are radial,
with the measure indicated by the subscript.

\begin{lemma}[Dissipation with a corrected wall value]\label{rw16:corrected}
Let $c=-Q(1)/h(1)$, $Z=Q+ch$, $\Psi=v_0Q+ch$ and
$D_0=-\Re(TZ,v_0Z)_m$. Then
\[
 Z(1)=\Psi(1)=0,\quad
 \Re(\partial_tQ,\Psi)_m=\tfrac12\partial_t\|Q\|_{v_0m}^2,\quad
 D_0\ge L^2\|Z\|_{v_0m}^2,\quad D_0\gtrsim_s\|D_kZ\|_{v_0m}^2 .
\]
\end{lemma}
\begin{proof}
\emph{Step 1. The wall moment.} By $Th=0$ and Green's identity, we have
\[
 (Q,h)_m=(T\Phi,h)_m=\big[m(\Phi'h-\Phi h')\big]_0^1=0 ,
\]
where we used $\Phi(1)=\Phi'(1)=0$ at the wall and the regularity at the axis. Therefore,
$(\partial_tQ,h)_m=0$ and $c=c(h,h)_m=(Z,h)_m$.
By $v_0(1)=1$, we get $Z(1)=\Psi(1)=0$ and $\Re(\partial_tQ,\Psi)_m=\Re(\partial_tQ,v_0Q)_m=\tfrac12\partial_t\|Q\|_{v_0m}^2$.

\emph{Step 2. The case $N\ge1$.} Completing the square, we obtain
\[
 D_0=-\Re(TZ,v_0Z)_m=
 \int v_0m\left(\left|Z'+\frac{v_0'}{2v_0}Z\right|^2+
        \left[k^2-\frac{|v_0'|^2}{4v_0^2}\right]|Z|^2\right)dr .
\]
On $r<d$, we have $v_0'/(2v_0)=(\vartheta-s)/r$, whose absolute
value is at most $s/r\le sk$, and on $[d,1]$ it vanishes. Since $k^2-s^2/r^2\ge(1-s^2)k^2+s^2L^2$, we obtain $D_0\ge L^2\|Z\|_{v_0m}^2$ and
$D_0\gtrsim_s\|D_k Z\|_{v_0m}^2$.

\emph{Step 3. The case $N=0$.} Integrating by parts twice, we get
\[
 D_0=\|Z'\|_{v_0m}^2+L^2\|Z\|_{v_0m}^2
       -\tfrac12\int_0^1 (v_0'/r)'|Z|^2dr .
\]
Let $\alpha=2-2s\in(0,1]$. As a measure on $(0,1)$, we have
\[
 (v_0'/r)'=\alpha(\alpha-2)d^{-\alpha}r^{\alpha-3}
 {\bf1}_{(0,d)}\,dr-\alpha d^{-2}\delta_d\le0,
\]
since $v_0'/r=\alpha d^{-\alpha}r^{\alpha-2}$ on $r<d$ and
$v_0'=0$ on $r>d$. The boundary term at $r=0$ vanishes by
$Z=O(r^2)$. Therefore, $D_0\ge\|D_kZ\|_{v_0m}^2\ge L^2\|Z\|_{v_0m}^2$. This completes the proof of the lemma.
\end{proof}

\begin{lemma}[Concentration of the regular wall harmonic]\label{rw16:bessel}
With the normalization $\int_0^1 mh^2dr=1$, the following estimates hold uniformly in
$N\ge0$ as $L\to\infty$:
\begin{align*}
 \|h\|_{m/v_0}^2&=1+o(1),&
 L^2\|Uh\|_{m/v_0}^2&\le32/9+o(1),\\
 \|D_k[(1-v_0)h]\|_{m/v_0}&=o(1),&
 \|D_kh\|_{v_0m}&\lesssim_s(N^2+L^2)^{1/2}.
\end{align*}
\end{lemma}
\begin{proof}
\emph{Step 1. The logarithmic derivative for $N\ge1$.} Let $I=I_N(Lr)$ be the regular modified Bessel solution,
so that $h$ is proportional to $rI'$. Let $q=I'/I$ and $F(r,q)=k^2-q^2-q/r$. By the modified Bessel
equation $(rI')'=rk^2I$, we have $q'=F(r,q)$. Since
$k'=-N^2/(r^3k)$ and $k/r-N^2/(r^3k)=L^2/(rk)$, we get
\begin{align*}
 F(r,k/2)-(k/2)'&=3k^2/4-L^2/(2rk)\ge k^2/4,\\
 F(r,k)-k'&=-L^2/(rk)<0.
\end{align*}
Here the first inequality uses $k^3r=\kappa^3/r^2\ge L^2$. For fixed $L$ and $N$, the expansions at $r=0$ are
\[
 q=N/r+L^2r/[2(N+1)]+O(r^3),\qquad
 k=N/r+L^2r/(2N)+O(r^3).
\]
Thus, $k/2<q<k$ near zero, and by the two differential inequalities, $q$ cannot cross either curve. Therefore, $h'/h=(rI')'/(rI')=k^2/q\in[k,2k]$.

\emph{Step 2. The logarithmic derivative for $N=0$.} In this case, $h$ is proportional to $rI_1(Lr)$, and
\[
 \max(L,2/r)\le \frac{h'}{h}=\frac{LI_0(Lr)}{I_1(Lr)}\le L+\frac2r .
\]
Indeed, $I_0>I_1$ follows from the cosine integral,
the lower bound $2/r$ follows from the power series, whose coefficients are positive, and the upper bound follows from the recurrence
$I_0-I_2=2I_1/(Lr)$ and $I_2\le I_1$.
Indeed, $R(x)=I_2(x)/I_1(x)$ satisfies
$R'=1-R^2-3R/x$, with $R(x)\sim x/4$ at zero. At $R=1$ we have $R'=-3/x<0$, which excludes a first crossing.

\emph{Step 3. The concentration at the wall.} Let $P=mh^2$. Since $(\log P)'=(\log m)'+2h'/h$, by the two previous steps, we have
\[
 (\log P)'\ge 2k-1/r\ge\sqrt3L\quad(N\ge1),\qquad
 (\log P)'\ge\max(2L-1/r,3/r)\ge3L/2\quad(N=0).
\]
For $N\ge1$, we used that $2k-1/r\ge2(r^{-2}+L^2)^{1/2}-r^{-1}\ge\sqrt3L\ge3L/2$, since the minimum of $x\mapsto2(x^2+L^2)^{1/2}-x$ is attained at $x=L/\sqrt3$. Therefore, $P(r)\le e^{-3Lt/2}P(r+t)$, and by the normalization, $\int_0^{1-t}P\,dr\le e^{-3Lt/2}$.
Since $U\le2(1-r)$, we have $U^2\le8\int_0^{1-r}t\,dt$ and
\[
 L^2\int_0^1 U^2P\,dr
 \le8L^2\int_0^1 t\int_0^{1-t}P(r)\,dr\,dt
 \le8L^2\int_0^\infty te^{-3Lt/2}\,dt=32/9 .
\]

\emph{Step 4. The region near the axis.} We first estimate $h(1/2)$ by the normalization on the
annulus $[3/4,7/8]$. For $N\ge1$, we have
$h'/h\ge k\gtrsim L+N$ on $[1/2,7/8]$ and
$m\gtrsim(N^2+L^2)^{-1}$ on this annulus, so that
\[
 1\ge\int_{3/4}^{7/8}mh^2\,dr
 \gtrsim \frac{e^{c(L+N)}}{N^2+L^2}\,h(1/2)^2 .
\]
On $(0,1/2)$, integrating $h'/h\ge k\ge N/r$, we get
$h(r)\le(2r)^N h(1/2)$, and therefore
\[
 P(r)\lesssim \frac{N^2+L^2}{N^2+L^2r^2}\,
     e^{-c(L+N)}r(2r)^{2N}
 \lesssim (1+L^2)e^{-c(L+N)}(2r)^{2N+1}.
\]
For $N=0$, by $m=1/r$ and $h'/h\ge L$ on the same annulus, we have
$h(1/2)^2\lesssim e^{-cL}$, and by $h'/h\ge2/r$, we get
$P(r)\lesssim e^{-cL}r^3$ on $(0,1/2)$.

\emph{Step 5. The change of weight.} The differences between the norms with the weights $m/v_0$, $v_0m$ and $m$ and the function $(1-v_0)h$ are supported in $r<d$,
where $v_0^{\pm1}\le(d/r)^{2s}$ and $|v_0'/v_0|\le2/r$.
For both branches the derivative bounds give
\[
 \frac{|D_k[(1-v_0)h]|^2}{v_0}
   +v_0|D_kh|^2
 \lesssim (v_0+v_0^{-1})(k^2+r^{-2})h^2
 \qquad (r<d).
\]
For $N\ge1$, use $k^2+r^{-2}\le(1+N^2+L^2)/r^2$. By Step~4 the error integral is bounded by $C(1+L+N)^4$ times
\[
 e^{-c(L+N)}
 \int_0^d (d/r)^{2s}(2r)^{2N+1}r^{-2}\,dr
 = e^{-c(L+N)}\,\frac{2(2d)^{2N}}{2N-2s}.
\]
For $N=0$, we replace $(2r)^{2N+1}$ by $r^3$, and the corresponding integral
is $d^2/(2-2s)$. In particular, since $2N-2s\ge2(1-s)$ when $N\ge1$, for $L\ge1$ we have
\begin{align*}
 &\sup_{N\ge0}\int_0^d
 \left[(1+L^2)(v_0+v_0^{-1})h^2+
 v_0|D_kh|^2+\frac{|D_k[(1-v_0)h]|^2}{v_0}\right]m\,dr\\
 &\hspace{15mm}\le C_s\sup_{N\ge0}(1+L+N)^4e^{-c(L+N)}
 \le C_s'e^{-cL/2}.
\end{align*}
This proves the first three estimates without fixing the angular order before taking the limit.
On $[d,1]$, we have $k\lesssim_d (N^2+L^2)^{1/2}$, and $1/r\lesssim_d L$ for $N=0$.
Using the upper bounds on $h'/h$ of the first two steps, we obtain the last estimate.
\end{proof}

\begin{lemma}[Absorption of the wall correction at $\nu L^2=2$]\label{rw16:wall}
Under the assumptions of Proposition~\ref{rw16:main}, we have
\begin{align*}
 -\nu\Re(TQ,\Psi)_m+\Re(ilUQ,\Psi)_m &\ge\tfrac14\nu D_0,\\
 \|D_kQ\|_{v_0m}+\|D_k\Psi\|_{m/v_0}&\le C_s\sqrt{D_0}.
\end{align*}
\end{lemma}
\begin{proof}
\emph{Step 1. The viscous term.} We write $\Psi=v_0Z+c(1-v_0)h$. Since $Th=0$, we have $TQ=TZ$.
By Lemmas~\ref{rw16:corrected} and~\ref{rw16:bessel}, we get
\[
 |c|\le\|Z\|_{v_0m}\|h\|_{m/v_0},\qquad
 |c(TZ,(1-v_0)h)_m|\le
 |c|\,\|D_kZ\|_{v_0m}\|D_k[(1-v_0)h]\|_{m/v_0}=o(1)D_0 .
\]

\emph{Step 2. The transport term.} Since $(UQ,v_0Q)_m$ and $|c|^2(Uh,h)_m$ are real, and $c=(Z,h)_m$, we have
\[
 \Re(ilUQ,\Psi)_m
 =-l\Im\bigl[(UZ,h)_m\overline{(Z,h)_m}\bigr].
\]
To keep the factor $1/2$, let $a\ne0$ and $b$ be real vectors, let $e_1=a/\|a\|$,
and write $b=b_1e_1+b_2e_2$ with a unit vector $e_2\perp e_1$. For
$z_j=(z,e_j)$, we have $(z,a)\overline{(z,b)}=\|a\|(b_1|z_1|^2+b_2z_1\bar z_2)$, and therefore
\[
 |\Im[(z,a)\overline{(z,b)}]|
 =\|a\|\,|b_2\Im(z_1\bar z_2)|
 \le\tfrac12\|a\|\|b\|(|z_1|^2+|z_2|^2).
\]
If $a$ and $b$ are collinear, the imaginary part vanishes. Taking
$z=\sqrt{v_0}Z$, $a=Uh/\sqrt{v_0}$ and $b=h/\sqrt{v_0}$
in $L^2(m\,dr)$, and using $|z_1|^2+|z_2|^2\le\|z\|^2$ and $\|Z\|_{v_0m}^2\le L^{-2}D_0$, we get
\begin{align*}
 |\Re(ilUQ,\Psi)_m|
 &\le\tfrac L2\|h\|_{m/v_0}\|Uh\|_{m/v_0}\|Z\|_{v_0m}^2\\
 &\le\tfrac12\sqrt{32/9+o(1)}\,\|Z\|_{v_0m}^2\le L^{-2}D_0 .
\end{align*}
To make the choice uniform, put
\[
 \alpha_L=\sup_{N\ge0}\tfrac L2\|h\|_{m/v_0}\|Uh\|_{m/v_0},
 \qquad
 d_L=\sup_{N\ge0}
 \frac{C_s}{L}\|h\|_{m/v_0}\|D_k[(1-v_0)h]\|_{m/v_0},
\]
where $C_s$ is the constant in $\|D_k Z\|_{v_0m}\le C_s\sqrt{D_0}$.
By Lemma~\ref{rw16:bessel},
$\limsup_{L\to\infty}\alpha_L\le2\sqrt2/3<1$ and $d_L\to0$.
Choose $L_s\ge1$ so that $\alpha_L\le1$, $d_L\le1/4$ and
$\max(\|h\|_{m/v_0},\|h\|_{v_0m})\le2$ for all $N\ge0$ and $L\ge L_s$. The last bound follows from the change-of-weight estimate in Step~5 of Lemma~\ref{rw16:bessel}. Take $\nu_0(s)\le\min(1,2/L_s^2)$. For $\nu L^2\ge2$ and $\nu\le\nu_0(s)$,
we have $L\ge L_s$ and
\[
 -\nu\Re(TQ,\Psi)_m+\Re(ilUQ,\Psi)_m
 \ge \nu\left(1-d_L-\frac{\alpha_L}{\nu L^2}\right)D_0
 \ge \tfrac14\nu D_0 .
\]

\emph{Step 3. The derivatives.} We use $\|D_kh\|_{v_0m}\lesssim_s\sqrt{N^2+L^2}$,
$k\ge\sqrt{N^2+L^2}$, and $|v_0'Z|\le2v_0|Z|/r$ in the derivative of $v_0Z$.
For $N\ge1$, $r^{-1}\le k$. For $N=0$, $Z=O(r^2)$ at zero. Integration by parts on $(0,d)$ gives
\[
 2s\int_0^d |Z|^2 r^{-1-2s}\,dr
 =-d^{-2s}|Z(d)|^2
 +2\Re\int_0^d Z'\overline Z r^{-2s}\,dr .
\]
Thus $\|Z/r\|_{v_0m,(0,d)}\le s^{-1}\|Z'\|_{v_0m,(0,d)}$. Writing $p=(N^2+L^2)^{1/2}$, we obtain
\begin{align*}
 p|c|&\le p\|Z\|_{v_0m}\|h\|_{m/v_0}
       \lesssim_s\|kZ\|_{v_0m}\lesssim_s\sqrt{D_0},\\
 \|D_kQ\|_{v_0m}
 &\le\|D_kZ\|_{v_0m}+|c|\,\|D_kh\|_{v_0m}\lesssim_s\sqrt{D_0},\\
 \|D_k\Psi\|_{m/v_0}
 &\le\|D_kZ\|_{v_0m}+\|(v_0'/v_0)Z\|_{v_0m}
       +|c|\,\|D_k[(1-v_0)h]\|_{m/v_0}
 \lesssim_s\sqrt{D_0}.
\end{align*}
The factor $p$ in the first line cancels the derivative of $h$ even for $N\gg L$.
\end{proof}

The time weight costs at most $\nu D_0/16$ when $\gamma\le\mu/400$. Indeed,
\[
 \|Q\|_{v_0m}\le
 (1+\|h\|_{v_0m}\|h\|_{m/v_0})\|Z\|_{v_0m}
 \le 5L^{-1}\sqrt{D_0}.
\]

\begin{lemma}[Poloidal estimate with physical forcing]\label{rw16:poloidal}
For $N\ge1$, we have
\begin{equation}
 \|Q\|_{\infty,s}+\sqrt\nu\|D_kQ\|_{2,s}
 +\|Lr\kappa D_k\omega\|_{\infty,s}
 +\sqrt\nu\|Lr\kappa S\omega\|_{2,s}\lesssim_s A_n .
 \label{enghw:scalar}
\end{equation}
For $N=0$, the first two terms satisfy the same bound with
$A_0=\|V_0(0)\|_{H_l^2}+\nu^{-1/2}\mathcal K$ and
$K=\|((1+Lr)F_r,(1+Lr)F_\theta,LrF_3)\|_s$.
\end{lemma}
\begin{proof}
\emph{Step 1. The poloidal energy.} Let $N\ge1$ and $\widetilde F_2=F_2+2\nu nlT\omega+4in^2l\Phi/\kappa^2$.
For smooth Cartesian modes the first spin can have order zero, so $\Psi$ itself need not vanish at the axis. Integrate first on $(\varepsilon,1)$. The identities $Q=-ir(\Delta_l V)_r+2nl\omega$ and $h=O(r^N)$ imply, for fixed $N,L$,
\[
 Q,Z=O(r^N),\qquad \Psi=O(r^{N-2s}),\qquad
 F_1,Z'=O(r^{N-1}).
\]
Both $mF_1\overline\Psi$ and $mZ'\overline\Psi$ are $O(r^{2N-2s})$ and tend to zero, even for $N=1$. Thus the preceding dissipation identity and the following pairing have no boundary term at zero. Since $\Psi(1)=0$ and $|m'/m|\le k$, we get
\[
 |(-F_1'-\widetilde F_2,\Psi)_m|
 \le C\|(F_1,k^{-1}\widetilde F_2)\|_{v_0m}\|D_k\Psi\|_{m/v_0}
 \le C_s\|(F_1,k^{-1}\widetilde F_2)\|_{v_0m}\sqrt{D_0} .
\]
Taking the inner product of the equation for $Q$ with $e^{2\gamma t}\Psi$ in $L^2(m\,dr)$ and using Lemmas~\ref{rw16:corrected}
and~\ref{rw16:wall}, $\gamma\|Q\|_{v_0m}^2\le\nu D_0/16$ and Young's inequality, we obtain
\[
 \tfrac12\partial_t\big(e^{2\gamma t}\|Q\|_{v_0m}^2\big)+\tfrac\nu8e^{2\gamma t}D_0
 \le C_s\nu^{-1}e^{2\gamma t}\|(F_1,k^{-1}\widetilde F_2)\|_{v_0m}^2 .
\]
Integrating in time and dividing by $\lambda_{N,L}$, we conclude that
\[
 \|Q\|_{\infty,s}+\sqrt\nu\|D_kQ\|_{2,s}
 \lesssim_s \|Q(0)\|_s+\nu^{-1/2}\|(F_1,k^{-1}\widetilde F_2)\|_{2,s}.
\]

\emph{Step 2. The couplings.} The two coupling terms in $k^{-1}\widetilde F_2$ satisfy
\[
 \|nl k^{-1}T\omega\|_s\lesssim_s N^{-1}\|Lr\kappa S\omega\|_s,
 \qquad
 \|n^2l\Phi/(k\kappa^2)\|_s
 \lesssim L^{s-1}N^{-s}\|\nabla_lV\|_2 .
\]
For the first inequality, $T=S-4\vartheta r^{-1}\partial_r$ and
$\vartheta/r=L^2r/\kappa^2\le L/(2N)$ give
\[
 \|nl k^{-1}T\omega\|_s
 \le\frac L N\left(\|r\kappa S\omega\|_s+
                 \frac{2L}{N}\|r\kappa\omega'\|_s\right).
\]
It remains to show that $L\|r\kappa\omega'\|_s\lesssim_s\|r\kappa S\omega\|_s$.
To prove the last bound, let $a_1=r^{1-s}$ and $d\sigma=r\kappa^2dr$.
Since the endpoint terms vanish, we have
\begin{align*}
 \Re(-S\omega,a_1^2\omega)_\sigma
 &=\|(a_1\omega)'\|_\sigma^2+
 \int_0^1\!\left(k^2-\frac{(1-s)^2}{r^2}\right)
       |a_1\omega|^2\,d\sigma
 \gtrsim_s\|a_1D_k\omega\|_\sigma^2,\\
 |(-S\omega,a_1^2\omega)_\sigma|
 &\le L^{-1}\|a_1 S\omega\|_\sigma\|a_1D_k\omega\|_\sigma ,
\end{align*}
where we used $|a_1'|\le(1-s)ka_1$, and we have $\|a_1 f\|_\sigma=\|r\kappa f\|_s$. For the second coupling inequality, by $|\Phi|\le r|V|$ and $\ScaledRadius=Lr/N\le L/N$, we have
\[
 \frac{n^2|l|r^{-s}|\Phi|}{k\kappa^2}\le\frac{N^2Lr^{2-s}}{\kappa^3}|V|
 =L^{s-1}N^{1-s}\frac{\ScaledRadius^{2-s}}{(1+\ScaledRadius^2)^{3/2}}|V|\le L^sN^{-s}|V| ,
\]
and we use $L\|V\|_2\le\|\nabla_lV\|_2$.
By Lemma~\ref{rw16:swirl}, the viscous term is bounded by $C_sA_n$. By
Lemma~\ref{rw16:coarse}, the curvature contribution is bounded by
\begin{align*}
 \nu^{-1/2}L^{s-1}N^{-s}\|\nabla_l V\|_{2,L^2}
 &\lesssim_s \nu^{-1}L^{s-1}N^{-s}\|V_n(0)\|_2
       +\frac{\nu^{-1/2}}{\mu N}\mathcal K
 \lesssim_s A_n ,
\end{align*}
since $L^{s-1}N^{-s}\le1$ and $\nu^{-1}\le L^2/2$.
This proves \eqref{enghw:scalar}.

\emph{Step 3. The case $N=0$.} The two couplings vanish, and
in the measure $dr/r$, integrating by parts and using $\Psi(0)=\Psi(1)=0$, we have
\[
 (il^2rF_r-lrF_3',\Psi)_m=
 il^2\int_0^1 F_r\overline\Psi\,dr+
 l\int_0^1 F_3\overline{\Psi'}\,dr .
\]
In this case $k=L$ and $m=1/r$. Hence
\begin{align*}
 |(il^2rF_r-lrF_3',\Psi)_m|
 &\le \|(LrF_r,LrF_3)\|_{v_0m}
       \|(L\Psi,\Psi')\|_{m/v_0}
 \lesssim_s K\sqrt{D_0}.
\end{align*}
Here $v_0m\asymp_s r^{1-2s}$ and we used Lemma~\ref{rw16:wall}.
For the initial value, $Q=-ir(\Delta_l V)_r$ when $n=0$, so that
$\|Q(0)\|_s\le\|\Delta_l V(0)\|_2$. The energy inequality of Step~1
now gives the assertion.
\end{proof}

\subsection{Axisymmetric swirl and reconstruction}

\begin{lemma}[The two axisymmetric swirl weights]\label{rw16:axis}
For $n=0$, let $S_0=\partial_r^2+3r^{-1}\partial_r-L^2$, and take $K$ and $A_0$
as in Lemma~\ref{rw16:poloidal}. Then the regular solution of
$(\mathcal L-\nu S_0)\omega=F_\theta/(lr)$ with $\omega(1)=0$ satisfies
\[
 \|Lr(1+Lr)(\partial_r,L)\omega\|_{\infty,s}
 +\sqrt\nu\|Lr(1+Lr)S_0\omega\|_{2,s}\lesssim_s A_0 .
\]
\end{lemma}
\begin{proof}
\emph{Step 1. The operators of second order.} We use the measure $r^bdr$ for $b=3-2s$ and $b=5-2s$. Let
$B_b=-\partial_r^2-br^{-1}\partial_r+L^2$,
$E_b=\|\omega'\|_b^2+L^2\|\omega\|_b^2$ and $h=\omega'$.
Since $h(r)=O(r)$ at the axis and $\omega(1)=0$, the two mixed products are
\begin{align*}
 \Re\int_0^1 r^{b-1} h'\bar h\,dr
 &=\tfrac12|h(1)|^2-\tfrac{b-1}{2}\|h/r\|_b^2,\\
 \Re\int_0^1 r^{b-1}\omega'\bar\omega\,dr
 &=-\tfrac{b-1}{2}\|\omega/r\|_b^2 .
\end{align*}
The first identity enters with the coefficient $3+b$, and the second with the coefficient $(b-3)L^2$. Therefore,
\begin{align*}
 \Re(-S_0\omega,B_b\omega)_b
 &=\|\omega''\|_b^2+\tfrac12(-b^2+4b+3)\|\omega'/r\|_b^2
       +\tfrac{3+b}{2}|\omega'(1)|^2\\
 &\quad +L^2\left(2\|\omega'\|_b^2-
        \tfrac{(b-3)(b-1)}2\|\omega/r\|_b^2\right)
       +L^4\|\omega\|_b^2 .
\end{align*}
For $3<b\le4$, integrating by parts, we get
\[
(b-1)\|\omega/r\|_b^2=-2\Re\int_0^1\omega'\bar\omega\,r^{b-1}dr\le2\|\omega/r\|_b\|\omega'\|_b,\qquad
\|\omega/r\|_b\le\frac{2\|\omega'\|_b}{b-1} .
\]
Therefore, the bracket is at least $[2-2(b-3)/(b-1)]\|\omega'\|_b^2=4\|\omega'\|_b^2/(b-1)$.
For $1<b\le3$, it is at least $2\|\omega'\|_b^2$. Since $-b^2+4b+3\ge3$ for $1<b\le4$, we obtain
\[
 \Re(-S_0\omega,B_b\omega)_b\ge c_0\big(\|S_0\omega\|_b^2+\|B_b\omega\|_b^2\big) .
\]
Similarly, by $2(b-3)/(b-1)\le2/3$ for $b\le4$, we have
\[
 \Re(-S_0\omega,\omega)_b
 = E_b-\tfrac12(b-3)(b-1)\|\omega/r\|_b^2\ge E_b/3 .
\]

\emph{Step 2. The weighted energy.} We take the inner product of the equation with $B_b\omega+M_sL^2\omega$ in $L^2(r^bdr)$.
The transport term is bounded by $2L\|\omega\|_b\|\omega'\|_b\le E_b$.
Here we can take $M_s=12$ for both weights. Write $\mathcal E_b=E_b+12L^2\|\omega\|_b^2$ and $g=F_\theta/(lr)$. For $\gamma\le\mu/400$,
\begin{align*}
 12\mu\Re(-S_0\omega,\omega)_b&\ge4\mu E_b,\qquad
 E_b+\gamma\mathcal E_b\le(\tfrac12+13/400)\mu E_b,\\
 |(g,B_b\omega+12L^2\omega)_b|
 &\le\tfrac12c_0\nu\|B_b\omega\|_b^2+\mu E_b+C\nu^{-1}\|g\|_b^2 .
\end{align*}
The second line uses $L^2\|\omega\|_b\le L\sqrt{E_b}$ and $L^2/\mu=1/\nu$. Integrating in time, we obtain
\[
 \|(\partial_r,L)\omega\|_{\infty,b}+\sqrt\nu\|S_0\omega\|_{2,b}
 \lesssim_s \|(\partial_r,L)\omega(0)\|_b+
              \nu^{-1/2}\|F_\theta/(lr)\|_{2,b},
\]
where the radial measure in each norm with the subscript $b$ is $r^bdr$.
We sum the squared inequalities for $b=3-2s$ and $b=5-2s$ with the coefficients $L^2$ and $L^4$, respectively, and use
\[
L^2r^{3-2s}+L^4r^{5-2s}\asymp r^{1-2s}[Lr(1+Lr)]^2.
\]
For the initial term write $V=V_0(0)$. The identities $V_\theta=lr\omega$ and $|\partial_\theta V_h|=|V_h|$ give
\begin{align*}
 Lr|\omega'|&\le|V_\theta'|+|V_\theta|/r\le 2|D_{\PlanePoint} V_h|,\qquad
 L^2r|\omega|=L|V_\theta|,\\
 \|Lr(1+Lr)(\partial_r,L)\omega(0)\|_s
 &\lesssim\|r^{-s}\nabla_l V_h\|_2+L\|r^{1-s}\nabla_l V_h\|_2
 \lesssim_s \|V\|_{H_l^2}
\end{align*}
by \eqref{engfr:hardy} on the Cartesian derivatives. This includes the term with only one power of $r$ at the axis.
\end{proof}

\begin{lemma}[Recovery of the Cartesian velocity for flat coefficients]\label{rw16:velocity}
For $G=C=I$ and $a=1$, and for all angular modes together, we have
\[
 \sqrt\nu\|\nabla_l V\|_{\infty,\ForcingSpace}+\nu\|\nabla_l^2 V\|_{2,\ForcingSpace}
 \le C_s(\sqrt\nu\|V(0)\|_{H_l^2}+\|F\|_{2,\ForcingSpace}).
\]
\end{lemma}
\begin{proof}
\emph{Step 1. The modes with $N\ge1$.} The Hessian estimate requires one further radial multiplier for the swirl.
Let $j=\kappa r^{-s}$. In the symmetric measure $d\sigma=r\kappa^2dr$, we have
\begin{align*}
 \Re(-S\omega,j^2\omega)_\sigma
 &=\int\bigl(|(j\omega)'|^2+(k^2-|j'/j|^2)|j\omega|^2\bigr)\,d\sigma,\\
 \|\kappa^2D_k\omega\|_s^2
 &\lesssim_s \Re(-S\omega,j^2\omega)_\sigma
 \le \|r\kappa S\omega\|_s\,\|\kappa^3\omega/r\|_s .
\end{align*}
By $|j'/j|=|\vartheta-s|/r\le sk$, $\kappa^3/r=\kappa^2 k$ and the Cauchy--Schwarz inequality, the second line follows from the first, and it gives $\|\kappa^2D_k\omega\|_s\lesssim_s\|r\kappa S\omega\|_s$.
We then apply \eqref{engtrrec:low}, \eqref{engtrrec:hess} and
Lemma~\ref{rw16:poloidal}.

\emph{Step 2. The Hessian for $N=0$.} By the exact identities of
Section~\ref{engtrrec:section}, we have
\[
 (\Delta_lV)_r=iQ/r,\qquad
 (\Delta_lV)_\theta=lrS_0\omega,\qquad
 (\Delta_lV)_3=-Q'/(lr).
\]
Since $Q=O(r^2)$, integrating by parts, we get
\[
2s\|Q/r\|_s^2=-|Q(1)|^2+2\Re\int_0^1Q'\bar Q\,r^{-2s}dr\le2\|Q'\|_s\|Q/r\|_s ,
\]
and therefore $\|Q/r\|_s\le s^{-1}\|Q'\|_s$.
Apply the scalar Dirichlet estimate in Step~3 of Lemma~\ref{rw06:timegraph} with weights $r^{-s}$ and $r^{1-s}$. Each horizontal Hessian component has angular order of absolute value at most three, since each horizontal derivative shifts the order by one. Consequently
\begin{align*}
 \|\nabla_l^2 V\|_{\ForcingSpace}
 &\lesssim_s \|(1+Lr)(\Delta_l V)_h\|_s
                   +\|Lr(\Delta_l V)_3\|_s\\
 &\lesssim_s \|Q'\|_s+L\|Q\|_s
           +\|Lr(1+Lr)S_0\omega\|_s .
\end{align*}
Lemmas~\ref{rw16:poloidal} and~\ref{rw16:axis} now yield the Hessian bound.

\emph{Step 3. The first derivatives for $N=0$.} Let $a=\Phi/r$ and $A=r^{-s}a$.
The equation for the first spin is $\Delta_{1,l}a=Q/r$. Taking its inner product with
$-r^{-2s}a$ in $L^2(r\,dr)$ and using $\|A'\|_2^2=\int_0^1|a'|^2r^{1-2s}dr-s^2\|a/r\|_s^2$, we get
\begin{align*}
 \|A'\|_2^2+(1-s^2)\|a/r\|_s^2+L^2\|a\|_s^2
 &=-\Re\int_0^1 Q\overline{a/r}\,r^{1-2s}\,dr
 \le\|Q\|_s\|a/r\|_s .
\end{align*}
The boundary terms vanish by $a(1)=0$ and $a=O(r)$ at the
axis. Since $r^{-s}a'=A'+sA/r$ and $1-s^2>0$, we obtain
$\|(a',a/r,La)\|_s\le C_s\|Q\|_s$.
Applying the scalar Dirichlet estimate used in \eqref{engrec:ell} to each
component with the weight $r^{1-s}$, we also get
\[
 \|r\nabla_l^2(ae_r)\|_s
 \lesssim_s\|r\Delta_l(ae_r)\|_s=\|Q\|_s .
\]
In particular, $\|Lr(a',a/r,La)\|_s\lesssim_s\|Q\|_s$.
For $V_3=-(a'+a/r)/l$, we differentiate first and then use $a''+a'/r-a/r^2=Q/r+L^2a$, which
avoids separate bounds for $a'/r$ and $a/r^2$:
\[
 l r V_3'=-r(a''+a'/r-a/r^2)=-Q-L^2ra,\qquad
 l^2r V_3=-lr(a'+a/r).
\]
Both right-hand sides are bounded in $L_s^2$ by $C_s\|Q\|_s$.
For $V_\theta=lr\omega$, integrating $|\omega|^2(r^{2-2s})'$ and $|\omega|^2(r^{4-2s})'$ by parts and using $\omega(1)=0$, we get
$L\|(1+Lr)\omega\|_s\lesssim_s L\|r(1+Lr)\omega'\|_s$,
and we apply Lemma~\ref{rw16:axis}.

\emph{Step 4. Summation.} In a circular polarization of the Cartesian tensor indices,
each component has the harmonics $n+j$ for its fixed shift $j$.
By Parseval's identity, we sum the squared modal norms both at a fixed time and in
$L^2$ in time. For the supremum in time, we use $\sup_t\sum_n b_n(t)^2\le\sum_n\sup_t b_n(t)^2$.
\end{proof}

\begin{lemma}[Pressure with the natural wall flux]\label{rw16:pressure}
For the flat equation, the physical pressure satisfies
\[
 \|\nabla_lp\|_{2,\ForcingSpace}\lesssim_s\|F\|_{2,\ForcingSpace}+\nu\|\nabla_l^2V\|_{2,\ForcingSpace}.
\]
\end{lemma}
\begin{proof}
Let $B=ilUV$ and $C_U=(\nabla_hU\cdot V_h)e_3$. Since $V$ is solenoidal
and has zero trace, we have
\begin{align*}
 \operatorname{div}_l B
 &=il\,\nabla_hU\cdot V_h+ilU\operatorname{div}_l V
 =\operatorname{div}_l C_U,\\
 (B-C_U)\cdot n\big|_{r=1}&=0,\qquad
 (B-C_U,\nabla_l\psi)_{L^2(D)}=0\quad(\psi\in H^1(D)).
\end{align*}
Therefore, $P_l B=P_l C_U$ by \eqref{engfr:neumann}, and similarly $P_l\partial_t V=0$. Since $\nabla_h U=-2\PlanePoint_h$, we have $P_l\big(B-2(\PlanePoint_h\cdot V_h)e_3\big)=-4P_l\big((\PlanePoint_h\cdot V_h)e_3\big)$. Applying $P_l$ to the equation, we obtain
\[
 \nabla_lp=P_l\{F+\nu\Delta_lV+4(\PlanePoint_h\cdot V_h)e_3\}.
\]
In $\ForcingSpace$, the axial component has the weight $Lr^{1-s}$, and the horizontal component contains the weight $Lr^{1-s}$ through $rw\partial_z$. By $|\PlanePoint_h|\le1$ and $L^{-2}\le\nu/2$, we have
\[
 \| (\PlanePoint_h\cdot V_h)e_3\|_{\ForcingSpace}
 \le L^{-2}\|L^2V_h\|_{\ForcingSpace}\le (\nu/2)\|\nabla_l^2V\|_{\ForcingSpace} .
\]
Applying \eqref{engfr:plain} to the formula for $\nabla_lp$, we complete the proof.
\end{proof}

\begin{lemma}[Coefficient perturbation and comparison of velocity norms]\label{rw16:coeff}
Under the assumptions of Proposition~\ref{rw16:main} on the coefficients, the
difference $R$ between the right-hand sides of the coordinate and the flat equations satisfies
\[
 \|R\|_{2,\ForcingSpace}\le C e_s(\nu\|\nabla_l^2V\|_{2,\ForcingSpace}+\|\nabla_lp\|_{2,\ForcingSpace}).
\]
Every solenoidal field $v$ satisfies $\|v\|_{\VelocitySpace}\le C_s\|\nabla_l v\|_{\ForcingSpace}$.
\end{lemma}
\begin{proof}
\emph{Step 1. The coefficient error.} Moving the difference between the coordinate and the flat operators to the right-hand side of the flat equation, we have
\[
 R=\nu[(G/a-I):D_{\PlanePoint}^2-(1/a-1)L^2]V+(I-C)\nabla_lp .
\]
First sum the angular modes in the flat estimates. Multiplication by a coefficient can mix these modes. Let $B=\operatorname{diag}(B_h,B_3)$ be any of the coefficient errors acting on the velocity index, including a scalar error times the identity. With $w=r^{-s}$,
\begin{align*}
 \|w\partial_\theta(B_h f_h)\|_2
 &\le\|B_h\|_\infty\|w\partial_\theta f_h\|_2+
           \|\partial_\theta B_h\|_\infty\|wf_h\|_2,\\
 \|w(1,Lr)B_hf_h\|_2&\le\|B_h\|_\infty\|w(1,Lr)f_h\|_2,\\
 \|LrwB_3 f_3\|_2&\le\|B_3\|_\infty\|Lrw f_3\|_2 .
\end{align*}
Here $G:D_{\PlanePoint}^2$ contracts derivative indices only, and $I-C$ preserves the two velocity blocks. In particular no term requires $\partial_\theta f_3$ or $wf_3$. Summing over the finitely many tensor indices and integrating in time gives the asserted bound, without derivatives of the coefficients in $t$ or $r$. For the moving coordinates, these bounds follow from \eqref{engfr:static} and the embedding $H^2(D)\hookrightarrow L^\infty(D)$.

\emph{Step 2. The velocity norms.} By $\partial_\theta=re_\theta\cdot D_{\PlanePoint}$ and $\partial_\theta e_\theta=-e_r$, we have
\[
 r^{-1}\partial_\theta^2 v_h
  = e_\theta\cdot\partial_\theta D_{\PlanePoint}v_h-e_r\cdot D_{\PlanePoint}v_h,\qquad
 ilv_3=-\operatorname{div}_h v_h .
\]
The first identity bounds the angular derivative with the singular radial weight. The second identity bounds the unweighted and the angular terms of $ilv_3$, and the remaining term is
$Lr\,|\partial_z v_3|=L^2r|v_3|$.
Both identities apply to each derivative of a solenoidal field.
\end{proof}

\begin{proof}[Proof of Proposition~\ref{rw16:main}]
\emph{Step 1. The estimates.} Let $\mathcal H$ be the left-hand side of \eqref{enghw:estimate}.
Choose $L_s$ and $\nu_0(s)$ as in Lemma~\ref{rw16:wall}. Let $M_{\rm n}$ be the value of $M_s$ from the nonaxisymmetric estimate in Lemma~\ref{rw16:swirl}. Fix
\[
 c_s=\min\big\{1/400,\,1/[4(1+M_{\rm n})]\big\}.
\]
This satisfies the restrictions for the velocity energy, both swirl estimates and the wall correction, also at $\mu=2$. Let $C_{\rm f}(s)$ be the combined flat constant in Lemmas~\ref{rw16:velocity} and~\ref{rw16:pressure}, and $C_{\rm m}$ the product constant in Lemma~\ref{rw16:coeff}. Applying the flat estimate to $F+R$ gives
\begin{align*}
 \mathcal H
 &\le C_{\rm f}(s)\big(\sqrt\nu\|V(0)\|_{H_l^2}+\|F\|_{2,\ForcingSpace}\big)
       +C_{\rm f}(s)C_{\rm m}e_s\mathcal H .
\end{align*}
Finally choose $e_s>0$ such that $C_{\rm f}(s)C_{\rm m}e_s\le1/2$. Then
\begin{align*}
 \tfrac12\mathcal H
 &\le C_{\rm f}(s)\big(\sqrt\nu\|V(0)\|_{H_l^2}+\|F\|_{2,\ForcingSpace}\big),\\
 \sqrt\nu\|V\|_{\infty,\VelocitySpace}+\nu\|\nabla_lV\|_{2,\VelocitySpace}
 &\lesssim_s\mathcal H .
\end{align*}
Here the second inequality follows from Lemma~\ref{rw16:coeff} applied to $V$ and to
each derivative of $V$. Dividing by $\sqrt\nu$, we obtain \eqref{enghw:target}.

\emph{Step 2. Existence.} For a force $f$, let
$\mathcal S_{\rm in}+\mathcal S_0 f$ be the solution of the flat equation together with its pressure, where $\mathcal S_{\rm in}$ has the initial
value $V(0)$ and zero force, and $\mathcal S_0f$ has zero initial value.
For fixed $\nu,l$ put
$A_{\rm f}v=\nu S_lv+\Pi_I(ilUv-2(\PlanePoint_h\cdot v_h)e_3)$.
The second term is bounded on solenoidal $L^2$. Hence $-A_{\rm f}$
generates an analytic semigroup on this space and
$D(A_{\rm f})=\mathscr D_l$. For solenoidal no-slip data in $H_l^2$
we take
\[
 V_0^m=e^{-A_{\rm f}/m}V(0)\in\bigcap_{k\ge1}D(A_{\rm f}^k),
 \qquad V_0^m\longrightarrow V(0)\quad\text{in }H_l^2 .
\]
Indeed $A_{\rm f}$ commutes with its semigroup and the graph norm
is equivalent to $H_l^2$ at fixed parameters. We approximate $f$ in
$L^2_\gamma\ForcingSpace$ by smooth forces compactly supported in time
and away from $r=0,1$. Radial cutoffs commute with $\partial_\theta$.
For these data the Duhamel formula gives time derivatives of all orders
in $L^2(D)$. Successive Stokes estimates on their equations justify
the integrations by parts above.

Applying \eqref{enghw:estimate} and \eqref{enghw:target} with flat
coefficients to differences, we obtain convergence of the velocities
in $C([0,T];L^2)\cap L^2_t H^1_0$ and of the Hessians and pressure
gradients in $L^2_\gamma\ForcingSpace$. For the pressure itself, Poincar\'e's inequality with the mean on $D_1=\{r>1/2\}$ gives
\[
 \|p\|_{H^1(D)}
 \lesssim\|D_{\PlanePoint}p\|_2+\|p\|_{L^2(D_1)}
 \lesssim\|\nabla_l p\|_{\ForcingSpace}
\]
since the axial component controls $L^2\|r^{1-s}p\|_2$ and $L\ge1$. Also, for $\varphi\in H_0^1(D)^3$,
\[
 |(f,\varphi)|
 \le\|f\|_{\ForcingSpace}
 \big(\|\varphi_h\|_2+L^{-1}\|r^{s-1}\|_3\|\varphi_3\|_6\big)
 \lesssim_s\|f\|_{\ForcingSpace}\|\varphi\|_{H^1}.
\]
Thus the limits satisfy the equation in $L_t^2H^{-1}$ with the prescribed initial and wall traces. For fixed $l,\nu$ the difference of two such flat solutions with the same data has $\partial_t V\in L_t^2 H^{-1}$ and $V\in L_t^2 H_0^1$. Testing by $V$ gives
\[
 \tfrac12\partial_t\|V\|_2^2+\nu\|\nabla_l V\|_2^2\le\|V\|_2^2,
 \qquad V(0)=0 .
\]
Hence $V=0$ and $\nabla_l p=0$. Since $l\ne0$, $p=0$ as well.

The coordinate equation is therefore equivalent, in the estimated class, to
$f=F+R[\mathcal S_{\rm in}+\mathcal S_0 f]$, where $R$ is the
coefficient error of Lemma~\ref{rw16:coeff}. Let $f_0=0$ and
\[
 f_{m+1}=F+R[\mathcal S_{\rm in}+\mathcal S_0 f_m].
\]
Since $\mathcal S_{\rm in}$ cancels in the differences, by Lemma~\ref{rw16:coeff} and the flat estimates with zero initial data, we have
\begin{align*}
 \|f_{m+1}-f_m\|_{2,\ForcingSpace}
   &=\|R[\mathcal S_0(f_m-f_{m-1})]\|_{2,\ForcingSpace}\\
   &\le C_{\rm f}(s)C_{\rm m} e_s\|f_m-f_{m-1}\|_{2,\ForcingSpace}
   \le 2^{-m}\|f_1\|_{2,\ForcingSpace}\qquad(m\ge1).
\end{align*}
Therefore, $f_m$ converges in $L^2_\gamma \ForcingSpace$. Passing to the limit in the
recursion, we obtain the force $f$ and the corresponding solution.
The uniqueness follows from the same difference inequality. Each flat evolution
uses the force only at earlier times, and so does the limiting solution.
All constants are independent of $T$.
\end{proof}

\section[Time-dependent coefficients]{The nonautonomous evolution}\label{eng:evolution}
Fix $l\ne0$, let $L=|l|$, $s=1/2$ and $0<\mu=\nu L^2\le2$. Write $A_t=\mathcal A_t=\Pi_t B_t$ as in Lemma~\ref{rw15:domain}. The frozen semigroup has generator $-A_t$. For a modal force $f$, we write
\begin{align*}
 \mathsf H_t&=(aJ)^{-1}\operatorname{diag}(G,1),&
 (\mathsf H_t\nabla_l q_t[f],\nabla_l\varphi)
   &=(f,\nabla_l\varphi),\\
 \Pi_t f&=f-\mathsf H_t\nabla_l q_t[f],&
 B_t v&=ilWv-2(\PlanePoint\cdot v_h)e_3
       -\nu a^{-1}(G:D_{\PlanePoint}^2-l^2)v .
\end{align*}
For $f\in\ForcingSpace_l$ and $\varphi\in H^1(D)$, the right-hand side is well defined since
\[
 |(f,\nabla_l\varphi)|\le \|f\|_{\ForcingSpace_l}
 (\|D_{\PlanePoint}\varphi\|_2+\|r^{-1/2}\varphi\|_2)
 \lesssim \|f\|_{\ForcingSpace_l}\|\varphi\|_{H^1}.
\]
By Lemma~\ref{rw15:domain}, $\|\Pi_t\|_{\ForcingSpace_l\to\ForcingSpace_l}\le C$ and
\[
 \Pi_t\ForcingSpace_l=\mathscr Q_l
 :=\{q\in\ForcingSpace_l:(q,\nabla_l\varphi)=0\ \text{for all }\varphi\in H^1(D)\}
 =\ker(I-\Pi_I)=\mathscr Y_l.
\]
Indeed $(\Pi_t f,\nabla_l\varphi)=0$ by the variational equation.
Conversely, for $q\in\mathscr Q_l$, choosing $\varphi=q_t[q]$ gives
$c\|\nabla_l q_t[q]\|_2^2\le0$, whence $\Pi_t q=q$. Taking
$\mathsf H_t=I$ gives the last equality. Thus the divergence condition
and the zero normal trace impose the same closed range at every time.
The identity $\Pi_t(\mathsf H_t\nabla_l\varphi)=0$ holds on $L^2$ for every $\varphi\in H^1(D)$ and on $\ForcingSpace_l$ whenever the argument belongs to that space.
For a given $F_l\in L^2_{\rm loc}\ForcingSpace_l$, the projected and the physical equations are related by
\[
 \partial_t v+A_t v=\Pi_t F_l,\qquad
 p=q_t[F_l-B_t v],\qquad
 \partial_t v+B_t v+\mathsf H_t\nabla_l p=F_l .
\]
For $v\in L^2_{\rm loc}\mathscr V_l$ with $\partial_t v\in L^2_{\rm loc}\ForcingSpace_l$ and $p\in L^2_{\rm loc}H^1(D)$,
\[
 (\partial_t v,\nabla_l\varphi)=\partial_t(v,\nabla_l\varphi)=0,
 \qquad \Pi_t\partial_t v=\partial_t v .
\]
Thus testing the physical equation against $\nabla_l\varphi$ gives the formula for $p$, and substituting it gives the projected equation. Conversely, the formula recovers the physical equation since
$(I-\Pi_t)(F_l-B_tv)=\mathsf H_t\nabla_lp$.
In particular, $F_l$ may have arbitrary divergence and normal flux. Below, we write $F$ for the physical force at the fixed mode and $q$ for a force in the solenoidal range.

Throughout this section, \(t\) denotes the coordinate time \(\tau\). We measure the force in $\ForcingSpace_l$ and the solution in the graph norm $\mathcal G_l$ of~\eqref{engfr:graph}. For data on $[0,T]$, extend the physical force by zero and each coefficient by its value at $t^\#=\min\{T,\max\{0,t\}\}$. The bound~\eqref{engfr:increment} persists since $|t^\#-u^\#|\le|t-u|$.
The auxiliary forces $q$ are defined on $[0,\infty)$ and may persist beyond $T$. We extend them and their zero-data responses by zero to $t<0$.
Let
\[
 b=\epsilon\sqrt\nu,\qquad 4\epsilon<c_{\rm low}\sqrt{\ell_0},\qquad
 T_*=\nu^{-1/2},\qquad I_j=[jT_*,(j+1)T_*).
\]
Here $c_{\rm low}$ is the minimum of the strip width $\epsilon_1$ and of the two rate constants at low frequencies in~\eqref{engax:time} and~\eqref{engb:flat}. We take $\nu_0\le1$ below the viscosity thresholds of both frequency ranges and then fix $\epsilon>0$ so that, in addition,
\[
 4\epsilon\sqrt{\nu_0}<1,\qquad
 2\epsilon\sqrt{\nu_0}\le2c_s ,
\]
with $c_s$ from~\eqref{enghw:target}. Thus $4b<1$ as required in
Lemma~\ref{rw18:real} with $L_0=L$, and $4b<c_{\rm low}\sqrt{\nu\ell_0}\le c_{\rm low}\sqrt{\nu L}$.
The low-frequency estimates hold with all three weights $b$, $2b$ and $4b$.
At high axial frequencies $2b\le2c_s\le c_s\nu L^2$.

We write $\|f\|_{L^2_cB}=\|e^{ct}f\|_{L^2_tB}$. On the interval $I_j$, we
set $t_j=jT_*$ and freeze the coefficients at the left endpoint, that is,
$A^{[j]}=A_{t_j}$. For $t\in I_j$, by
\eqref{engfr:increment}, we have
\[
 0\le\sqrt\nu(t-t_j)\le1,\qquad
 \|(A_t-A^{[j]})v\|_{\ForcingSpace_l}\le 2Ce\mathcal G_l(v).
\]
We also need $A^{[j]}$ at later times, since the response to a force
in $I_j$ persists after $t_{j+1}$. For this fixed operator, the line for the
weight $e^{4bt}$ at the frequency $\xi$ is
\[
 z=-4b+i\xi=il(\lambda-1),\qquad
 \lambda=1+\xi/l+4ib/l,\qquad
 |l\Im\lambda|=4b\le\epsilon_1\sqrt{\nu L}.
\]
Therefore, \eqref{engfr:frozen} bounds the resolvent on the entire line.
For $0\le\theta\le1$ take $G_\theta=-A_{\theta t_j}$ in Lemma~\ref{rw18:frozen}(ii). The path starts at the flat generator, has the common domain $\mathscr D_l$, and satisfies
$\ker(z-G_\theta)=\{0\}$ by Lemma~\ref{node:frozen-full-domain}.
Consequently a force which vanishes before $t_j$ produces zero
velocity for $t<t_j$. In the applications of Plancherel's theorem below, we replace the norms of $\VelocitySpace_l$, $\ForcingSpace_l$ and $Z_l$ by the equivalent square
roots of the sums of the squared component norms.

\begin{lemma}[Decay of the response to a localized force]\label{rw19:tail}
Let $q$ be a solenoidal force in $L^2_{2b}\ForcingSpace_l$. Denote by $y_j$ the causal solution of
\[
 (\partial_t+A^{[j]})y_j=\mathbf 1_{I_j}q,\qquad y_j(0)=0.
\]
Then, for $a_j=\|e^{2bt}q\|_{L^2(I_j;\ForcingSpace_l)}$ and $k\ge j$, we have
\[
 \|e^{2bt}\mathcal G_l(y_j)\|_{L^2(I_k)}
 \le C e^{2\epsilon}e^{-2\epsilon(k-j)}a_j.
\]
For $k<j$, the solution vanishes on $I_k$.
\end{lemma}
\begin{proof}
\emph{Step 1. The weight $4b$.} Let $q_j=\mathbf 1_{I_j}q$.
First take $q_j\in C_c^\infty(I_j^\circ;H_l\cap\ForcingSpace_l)$.
By Lemma~\ref{rw18:frozen}, the causal inverse vanishes for $t<t_j$.
With $\widehat h(\xi)=\int_{\mathbb R}e^{-it\xi}h(t)\,dt$ and
$z=-4b+i\xi$, its Fourier representation is
\[
 \widehat{e^{4bt}y_j}(\xi)=(z+A^{[j]})^{-1}\widehat{e^{4bt}q_j}(\xi).
\]
By Plancherel's identity for each of the three terms in~\eqref{engfr:graph}
and the frozen resolvent bound~\eqref{engfr:frozen} on the ordinary
domain (Lemma~\ref{node:frozen-full-domain}), we obtain
\[
 \|e^{4bt}\mathcal G_l(y_j)\|_{L^2_t}^2
 \lesssim \frac1{2\pi}\int_{\mathbb R}
 \mathcal G_l\!\left((z+A^{[j]})^{-1}\widehat{e^{4bt}q_j}(\xi)\right)^2 d\xi
 \lesssim \|e^{4bt}q_j\|_{L^2_t\ForcingSpace_l}^2 .
\]
For general $q_j$, approximate in $L^2_{4b}\ForcingSpace_l$ by
smooth fields supported in $I_j^\circ$ as in
Lemma~\ref{node:frozen-full-domain}, and apply $\Pi_I$ to the approximants.
Since $\Pi_I q_j=q_j$, the resulting $q_j^m$ still converge to $q_j$.
The preceding estimate applied to differences gives
\[
 y_j^m\to y_j\quad\text{in }L^2_{4b}\mathscr V_l,\qquad
 \partial_t y_j^m=q_j^m-A^{[j]}y_j^m\to q_j-A^{[j]}y_j
      \quad\text{in }L^2_{4b}\ForcingSpace_l .
\]
Both limits hold on the whole time line. Since
$\mathscr V_l\hookrightarrow H^1_0$ and
$\ForcingSpace_l\hookrightarrow H^{-1}$, the Lions--Magenes lemma gives
convergence in $C_{\rm loc}(\mathbb R;L^2)$. In particular
$y_j=0$ for $t\le t_j$, including $j=0$.

\emph{Step 2. The weight $2b$.} We use $e^{2bt}\le e^{-2bkT_*}e^{4bt}$ for $t\ge kT_*$, and $e^{4bt}\le e^{2b(j+1)T_*}e^{2bt}$ on $I_j$, where $q_j$ is supported. Then
\begin{align*}
 \|e^{2bt}\mathcal G_l(y_j)\|_{L^2(I_k)}
 &\le e^{-2bkT_*}\|e^{4bt}\mathcal G_l(y_j)\|_{L^2(0,\infty)}\\
 &\le C e^{-2bkT_*}\|e^{4bt}q\|_{L^2(I_j;\ForcingSpace_l)}\\
 &\le C e^{-2bkT_*+2b(j+1)T_*}a_j .
\end{align*}
Since $bT_*=\epsilon$, this completes the proof of the lemma.
\end{proof}

\begin{lemma}[The time-dependent equation with zero initial data]\label{rw19:zero}
There is an $e_*>0$, independent of $T$, $l$ and $\nu$, such that, whenever $e\le e_*$, the equation $(\partial_t+A_t)v=q$ with a solenoidal $q\in L^2_{2b}\ForcingSpace_l$ has a solution with zero initial data satisfying
\begin{equation}\label{eng:evol0}
 \|e^{2bt}\mathcal G_l(v)\|_{L^2_t}\le C_\epsilon\|q\|_{L^2_{2b}\ForcingSpace_l}.
\end{equation}
\end{lemma}
\begin{proof}
\emph{Step 1. The error of the frozen solutions.} For compactly supported $q$, let $\mathcal S q=\sum_{j\ge0}y_j$.
Each summand satisfies
\[
 (\partial_t+A_t)y_j=\mathbf1_{I_j}q+(A_t-A^{[j]})y_j .
\]
Let $\mathcal E q=\sum_{j\ge0}(A_t-A^{[j]})y_j$, and
fix an interval $I_k$. By causality, the terms with $j>k$ vanish on $I_k$.
For $j\le k$, let $m=k-j$. By $\sqrt\nu T_*=1$, we have
$m\le\sqrt\nu(t-t_j)\le m+1$ on $I_k$. By
\eqref{engfr:increment} and Lemma~\ref{rw19:tail}, we obtain
\begin{align*}
 \|e^{2bt}(A_t-A^{[j]})y_j\|_{L^2(I_k;\ForcingSpace_l)}
 &\le Ce\big((1+m)^{3/4}+1+m\big)
             \|e^{2bt}\mathcal G_l(y_j)\|_{L^2(I_k)}\\
 &\le C\exp(2\epsilon)e K_m a_j,\qquad
 K_m=e^{-2\epsilon m}\big((1+m)^{3/4}+1+m\big).
\end{align*}
By the triangle inequality on $I_k$, we have
\[
\|e^{2bt}\mathcal E q\|_{L^2(I_k;\ForcingSpace_l)}
 \le C\exp(2\epsilon)e\sum_{j=0}^k K_{k-j}a_j .
\]
Let $\rho=e^{-2\epsilon}<1$. By $(1+m)^{3/4}\le1+m$, we have
\[
 \sum_{m\ge0}K_m\le2\sum_{m\ge0}(1+m)\rho^m
             =\frac{2}{(1-\rho)^2}.
\]
We extend $a_j$ by zero to negative indices. By Minkowski's inequality in $\ell^2$, we get
\begin{align*}
 \|\mathcal E q\|_{L^2_{2b}\ForcingSpace_l}
 &\le C\exp(2\epsilon)e\left(\sum_k\Big|\sum_{m\ge0}K_m a_{k-m}\Big|^2\right)^{1/2}\\
 &\le C\exp(2\epsilon)e\sum_{m\ge0}K_m\left(\sum_k a_{k-m}^2\right)^{1/2}
 \le C_\epsilon e\|q\|_{L^2_{2b}\ForcingSpace_l}.
\end{align*}
Similarly, with $K_m$ replaced by $\rho^m$, by Lemma~\ref{rw19:tail}, we have, for $N\ge M\ge0$,
\[
 \left\|e^{2bt}\mathcal G_l\left(\sum_{j=M}^N y_j\right)\right\|_2
 \le \frac{Ce^{2\epsilon}}{1-\rho}
       \left(\sum_{j=M}^N a_j^2\right)^{1/2}.
\]
Thus, the partial sums of $\mathcal Sq$ form a Cauchy sequence in the weighted graph norm.

\emph{Step 2. The equation at the endpoints.} We first take a smooth force supported on
finitely many intervals. Let $t_j=jT_*$, let
$E_j(t)=e^{-tA^{[j]}}$ on the unweighted solenoidal $L^2$ space, and let $S=\nu S_l$. As in Lemma~\ref{rw18:frozen}, we have $\|(A^{[j]}-S)v\|_2\le d\|Sv\|_2+C_{\nu,l}\|v\|_2$ with $d<1/4$. For $|\arg z|\le 2\pi/3$ and $\lambda\ge0$, we have
\[
|z+\lambda|^2\ge|z|^2+\lambda^2-|z|\lambda\ge(|z|+\lambda)^2/4 .
\]
By the spectral theorem, we get
\[
 \|(A^{[j]}-S)(z+S)^{-1}\|\le2d+2C_{\nu,l}/|z|<1
 \qquad(|z|\ \text{sufficiently large}).
\]
By the Neumann series, we have $\|(z+A^{[j]})^{-1}\|\le C/|z|$ for $|\arg z|\le2\pi/3$ and $|z|$ sufficiently large. Therefore, $E_j(t)$ is an analytic, strongly continuous semigroup. For smooth data, the frozen solution is
\[
 y_j(t)=
 \begin{cases}
  0, &t<t_j,\\
  \displaystyle\int_{t_j}^t E_j(t-u)q(u)\,du,
       &t_j\le t\le t_{j+1},\\
  E_j(t-t_{j+1})y_j(t_{j+1}),&t>t_{j+1}.
 \end{cases}
\]
By the strong continuity, we have $y_j(t_j^-)=y_j(t_j^+)=0$ and
$y_j(t_{j+1}^+)=y_j(t_{j+1}^-)$.
Therefore, $\partial_ty_j$ has no point masses, and, in the sense of distributions on the whole time line,
\[
 (\partial_t+A_t)\sum_j y_j
   =\sum_j\mathbf1_{I_j}q+\sum_j(A_t-A^{[j]})y_j=q+\mathcal E q .
\]
For general $q$, take smooth solenoidal approximants $q^m$ as in
Lemma~\ref{rw19:tail} and truncate in time. Step~1 and the bound
$\mathcal A_t:\mathscr V_l\to\ForcingSpace_l$ following
Lemma~\ref{rw15:increment} give, at fixed $\nu,l$,
\begin{align*}
 \mathcal S q^m&\longrightarrow\mathcal S q
     &&\text{in } L^2_{2b}\mathscr V_l,\\
 \partial_t\mathcal S q^m
 &=q^m+\mathcal E q^m-A_t\mathcal S q^m
   \longrightarrow q+\mathcal E q-A_t\mathcal S q
     &&\text{in } L^2_{2b}\ForcingSpace_l .
\end{align*}
This proves the distributional identity also at the endpoints for
the limiting solution. The range of $\mathcal E$ is solenoidal, since $A_t y_j$ and $A^{[j]}y_j$ are solenoidal. By the frozen causality, for every $s_0\ge0$, we have
\[
 q|_{(-\infty,s_0)}=0\quad\Longrightarrow\quad
 (\mathcal S q,\mathcal E q)|_{(-\infty,s_0)}=0 .
\]

\emph{Step 3. The exact equation.} For an input $f$, the function $v=\mathcal S f$
has the force $f+\mathcal E f$, so that we need $(I+\mathcal E)f=q$.
On $\mathcal Q=L^2_{2b}(0,\infty;\mathscr Q_l)$, the preceding estimates give
\[
 \|\mathcal E\|_{\mathcal Q\to\mathcal Q}
 \le \frac{2C\exp(2\epsilon)}{(1-\exp(-2\epsilon))^2}\,e=:C_\epsilon e ,
\]
where $C$ is independent of $T,l,\nu$ and $\epsilon$ in the stated range.
Taking $e_*$ small enough so that $C_\epsilon e_*\le1/2$, we have $\|\mathcal E\|_{\mathcal Q\to\mathcal Q}\le1/2$. Let
$f_M=\sum_{m=0}^M(-\mathcal E)^m q$. In $L^2_{2b}\ForcingSpace_l$, we have
\begin{align*}
 (I+\mathcal E)f_M&=q-(-\mathcal E)^{M+1}q,&
 \|(-\mathcal E)^{M+1}q\|&\le 2^{-M-1}\|q\|,\\
 \sum_{m\ge0}\|(-\mathcal E)^m q\|&\le2\|q\|.&
\end{align*}
Since the solenoidal forcing space is closed, the limit $f$ belongs to it.
By continuity, $(I+\mathcal E)f=q$ and
$(\partial_t+A_t)\mathcal S f=q$.
By $\|f\|\le2\|q\|$ and the graph estimate for $\mathcal S$, we obtain~\eqref{eng:evol0}. On the whole time line, $v=0$ for $t<0$, and $\partial_t v=q-A_t v$ across $t=0$. By the energy trace in the proof of the next lemma, we conclude that $v(0)=0$.
\end{proof}

\begin{lemma}[Uniqueness for the time-dependent coefficients]\label{der:energyunique}
On a finite time interval, two solutions of the projected equation in $L^2_t\mathscr V_l$ with the same force and initial value coincide. For the physical equation the same velocity uniqueness holds at every $l$, including $l=0$, for $v\in L^2_t H_0^1(D)$ and $p\in L^2_tL^2(D)$ with the coefficients of Section~\ref{seriesII:intro}.
\end{lemma}
\begin{proof}
\emph{Step 1. The coefficients.} Let $d$ be the difference of the two solutions, and let
\[
 M=\mathsf H^{-1},\qquad D_0=a^{-1}\operatorname{diag}(G,1),\qquad
 K_{ij\alpha\beta}=M_{ij}(D_0)_{\alpha\beta}.
\]
Both $M$ and $D_0$ are uniformly positive definite. By the bounds on $\eta$ in $L_t^\infty H^3$, on $D_{\PlanePoint}\eta_t$ in $L_t^\infty L^2$ and on $a_t$ in \eqref{seriesII:coef-size}, we have
\[
 M,D_0\in L^\infty_t W^{1,4}(D),\qquad M_t\in L^\infty_t L^2(D),
\]
where we used $D_{\PlanePoint}^2\eta\in H^1(D)\hookrightarrow L^4(D)$ and $M_t=-M(\partial_t\mathsf H)M$.

\emph{Step 2. The energy space.} For every fixed $(\nu,l)$, by Lemmas~\ref{rw15:domain} and~\ref{rw15:mult} and~\eqref{engfr:graph}, we have
\begin{align*}
 \|u\|_{H^1_0}&\le C_l\|\nabla_l u\|_{\VelocitySpace_l},\\
 \|A_tu\|_{\ForcingSpace_l}
 &\le C\|B_tu\|_{\ForcingSpace_l}\\
 &\le C_l\big(\|u\|_{\VelocitySpace_l}+\|\Phi[u]\|_Z+
                  \nu\|\nabla_l^2u\|_{\ForcingSpace_l}\big)
 \le C_{\nu,l}\mathcal G_l(u).
\end{align*}
In this step, the constants may depend on the fixed mode and on the viscosity. For $f\in \ForcingSpace_l$, the horizontal components belong to $L^2(D)$, and by H\"older's inequality with $5/6=1/3+1/2$, we have
\[
 \|f_3\|_{L^{6/5}(D)}
 \le \|r^{-1/2}\|_{L^3(D)}\|r^{1/2}f_3\|_2
 \le C_l\|f\|_{\ForcingSpace_l},\qquad H_0^1(D)\hookrightarrow L^6(D).
\]
By duality, we get $\ForcingSpace_l\hookrightarrow H^{-1}(D)$. Let $u_t=q-A_tu$, where $q$ is locally square integrable with values in $\ForcingSpace_l$ and $\mathcal G_l(u)$ is locally square integrable. By the Lions--Magenes lemma and Ladyzhenskaya's inequality, we obtain
\[
 u\in L^2_{\rm loc} H^1_0,\quad u_t\in L^2_{\rm loc}H^{-1}
 \ \Longrightarrow\ u\in C_{\rm loc}L^2,\quad
 \int\|u\|_4^4\,dt\le C\sup_t\|u\|_2^2\int\|D_{\PlanePoint}u\|_2^2\,dt
\]
on each compact time interval. For the projected equation we recover the pressure of the difference as $p=q_t[-B_t d]\in L^2_tH^1(D)$.
For the physical equation at any $l$, the difference satisfies
\[
 d_t=\nu D_0:\nabla_l^2d-ilWd+2(\PlanePoint\cdot d_h)e_3-\mathsf H\nabla_l p.
\]
Testing against $\phi\in H_0^1(D)^3$ and integrating by parts once gives
\[
 |\langle d_t,\phi\rangle|
 \lesssim_{\nu,l}(\|d\|_{H^1}+\|p\|_2)\|\phi\|_{H^1},
\]
since $W^{1,4}(D)$ acts by multiplication on $H^1_0(D)$. Thus in both cases $d_t\in L^2_t H^{-1}$ and $d\in C([0,T];L^2)$.

\emph{Step 3. The time derivative.} Since $M\mathsf H=I$, $\operatorname{div}_l d=0$ and $d|_{\partial D}=0$, and since $M$ is real and symmetric, we have
\[
 \langle\mathsf H\nabla_l p,Md\rangle=-(p,\operatorname{div}_l d)=0,\qquad
 \Re(ilWd,Md)=0 .
\]
We claim that the time term satisfies
\[
 2\Re\langle d_t,Md\rangle
 =\partial_t(d,Md)-(d,M_t d).
\]
Indeed, we mollify $d$ in time on a compact
interior interval $I$. The multiplication by $M$ is continuous on
$L^2(I;H^1_0)$, since
\[
 \|D_{\PlanePoint}(Mv)\|_2
 \le \|M\|_\infty\|D_{\PlanePoint}v\|_2+\|D_{\PlanePoint}M\|_4\|v\|_4 .
\]
Therefore, $Md_\delta\to Md$ in $L^2(I;H^1_0)$ and
$(d_\delta)_t\to d_t$ in $L^2(I;H^{-1})$. By H\"older's inequality, we also have
\begin{align*}
 &\|(d_\delta,M_t d_\delta)-(d,M_t d)\|_{L^1(I)}\\
 &\qquad\le\|M_t\|_{L^\infty(I;L^2)}
      \|d_\delta-d\|_{L^2(I;L^4)}
      \big(\|d_\delta\|_{L^2(I;L^4)}+\|d\|_{L^2(I;L^4)}\big)\longrightarrow0 .
\end{align*}
Here we used that $d_\delta\to d$ in $L^4(I;L^4)$ and that $I$ is bounded. Passing
to the limit in the product rule for $(d_\delta,Md_\delta)$, we obtain
the claim.

\emph{Step 4. The energy inequality.} Let $\partial^l=(\partial_1,\partial_2,il)$, and sum over repeated indices. Integrating by parts, we get
\begin{align*}
 -\Re\langle D_0:\nabla_l^2 d,Md\rangle
 &=\Re\int_D K_{ij\alpha\beta}
       (\partial^l_\beta d_j)\overline{\partial^l_\alpha d_i}\,d\PlanePoint
   +\Re\int_D(\partial_\alpha K_{ij\alpha\beta})
       (\partial^l_\beta d_j)\overline{d_i}\,d\PlanePoint\\
 &\ge m_0\|\nabla_ld\|_2^2
       -C\|D_{\PlanePoint}K\|_4\|d\|_4\|\nabla_l d\|_2 .
\end{align*}
Here $\partial_3 K=0$, and $m_0$ is the product of the uniform lower bounds for the eigenvalues of $M$ and $D_0$, since $K=M\otimes D_0$ is positive definite on matrices. By Ladyzhenskaya's inequality $\|d\|_4^2\le C\|d\|_2\|\nabla_ld\|_2$ and Young's inequality, we have
\begin{align*}
 C\nu\|D_{\PlanePoint} K\|_4\,\|d\|_4\|\nabla_l d\|_2
 &\le \tfrac{m_0\nu}{4}\|\nabla_l d\|_2^2+
           C\nu\|D_{\PlanePoint} K\|_4^4\|d\|_2^2,\\
 |(d,M_t d)|&\le C\|M_t\|_2\|d\|_2\|\nabla_l d\|_2\\
 &\le \tfrac{m_0\nu}{4}\|\nabla_l d\|_2^2+
           C\nu^{-1}\|M_t\|_2^2\|d\|_2^2 .
\end{align*}
The shear term is bounded by $C\|d\|_2^2$. Let $H_d=(d,Md)\asymp\|d\|_2^2$. Step~3 gives $H_d'\in L^1(0,T)$, and $d(0)=0$ gives $H_d(0)=0$ by continuity in $L^2$. Combining the estimates yields
\[
 H_d'\le C\big(1+\nu\|D_{\PlanePoint} K\|_4^4+\nu^{-1}\|M_t\|_2^2\big)H_d,
 \qquad H_d(0)=0.
\]
Since $\|D_{\PlanePoint}K\|_4$ and $\|M_t\|_2$ are bounded in time, the coefficient is integrable on each finite interval. By Gronwall's inequality, we get $H_d=0$ and $d=0$.
\end{proof}

\begin{lemma}[Nonzero initial data]\label{rw19:initial}
Under the coefficient and parameter assumptions of Lemma~\ref{rw19:zero}, let $v_0\in\mathscr D_l$ and $F\in L^2_{2b}(0,\infty;\ForcingSpace_l)$. The solution of $(\partial_t+A_t)v=\Pi_tF$, $v(0)=v_0$, satisfies
\[
 \|e^{bt}v\|_{L^\infty \VelocitySpace_l}
 +\nu^{-1/2}\|e^{2bt}\mathcal G_l(v)\|_{L^2_t}
 \le C_\epsilon\left(\|v_0\|_{H^2_l}+\nu^{-1/2}\|F\|_{L^2_{2b}\ForcingSpace_l}\right).
\]
\end{lemma}
\begin{proof}
\emph{Step 1. The flat evolution.} The initial coordinates satisfy $a(0)=J(0)=1$ and $G(0)=I$. Thus, $B_0=ilW-2(\PlanePoint\cdot(\,\cdot\,)_h)e_3-\nu\Delta_l$, and $-A_0=-\Pi_0 B_0$ is the flat projected generator. Let $h=e^{-tA_0}v_0$. To write~\eqref{engb:flat} in the graph norm, we use
\[
 \nu^{-1/2}\nu\mu^{1/3}=\nu^{5/6}L^{2/3},\qquad
 \|\Phi_n\|_Z^2=(1+n^2)\|r^{-s}\Phi_n\|_2^2
                   +L^2\|r^{1-s}\Phi_n\|_2^2 .
\]
For $|n|\ge1$, we have $1+\kappa^2\le2\kappa^2$ with $\kappa^2=n^2+L^2r^2$, so that the last term in~\eqref{engb:flat} bounds $L\|\Phi_n\|_{L_t^2 Z}$. For $n=0$, this term appears directly in~\eqref{engax:time}. Apply Lemma~\ref{rw17:physical} to $L_z^{-1/2}v_0e^{ilz}$. With $v_{0,\mathrm{ax}}$ the axisymmetric part of $v_0$, this gives
\[
 \|v_{0,\mathrm{ax}}\|_{H_l^2}^2+
 \sum_{n\ne0}\big(\|T\Phi_{0,n}\|_s^2+\|r\kappa S\Omega_{0,n}\|_s^2\big)
 \lesssim \|v_0\|_{H_l^2}^2,
\]
since averaging simultaneous rotations of the argument and the vector is bounded on $H_l^2$.
Summing the squared angular estimates at $\gamma=4b$ on finite intervals and letting their lengths tend to infinity gives
\[
 \|e^{4bt}h\|_{L^\infty \VelocitySpace_l}+\nu^{-1/2}\|e^{4bt}\mathcal G_l(h)\|_{L^2_t}
 \lesssim\|v_0\|_{H^2_l}.
\]

Since $e^{-tA_0}$ preserves $\mathscr D_l$, we have $h(t)\in\mathscr D_l$ with $\mathcal G_l(h(t))<\infty$ for almost every $t$. Thus $h\in L^2_{4b}\mathscr V_l$.

\emph{Step 2. The force of the moving coordinates.} We decompose $v=h+w$, where
\[
 (\partial_t+A_t)w=g,\qquad w(0)=0,\qquad
 g=\Pi_t F+(A_0-A_t)h .
\]
We decompose the flat
pressure as $p_0[h]=p_{d,0}[h]+p_{\Phi,0}[h]$ into its viscous and shear
parts, and let $\delta H=\mathsf H_t-\mathsf H_0$. By the projection identity in the
proof of Lemma~\ref{rw15:increment}, we have
\begin{align*}
 (A_t-A_0)h&=R_d+R_\Phi,\\
 R_d&=\Pi_t\big[(B_t-B_0)h+\delta H\nabla_l p_{d,0}[h]\big],\qquad
 R_\Phi=\Pi_t\big[\delta H\nabla_l p_{\Phi,0}[h]\big].
\end{align*}
Let $t_\nu=\sqrt\nu\,t$, so that $\nu t=\sqrt\nu\,t_\nu$. By the same proof, we have
\begin{align*}
 \|R_\Phi\|_{\ForcingSpace_l}
 &\lesssim e\sqrt\nu\,t_\nu\, L\|\Phi_h\|_Z,\\
 \|R_d\|_{\ForcingSpace_l}
 &\lesssim e(\nu^{3/8}t_\nu^{3/4}+\nu^{1/2}t_\nu)\,\nu\|\nabla_l^2h\|_{\ForcingSpace_l}.
\end{align*}
We have $e^{-2bt}=e^{-2\epsilon t_\nu}$, and $\sup_{t_\nu\ge0}t_\nu^q e^{-2\epsilon t_\nu}=(q/(2\epsilon))^q\exp(-q)$ for $q>0$.
By Step~1, we also have
\[
 L\|e^{4bt}\Phi_h\|_{L_t^2Z}\le C\|v_0\|_{H_l^2},\qquad
 \nu\|e^{4bt}\nabla_l^2h\|_{L_t^2\ForcingSpace_l}\le C\nu^{1/2}\mu^{-1/3}\|v_0\|_{H_l^2}=C\nu^{1/6}L^{-2/3}\|v_0\|_{H_l^2} .
\]
Since $3/8+1/6=13/24$ and $1/2+1/6=2/3$, we obtain
\begin{align*}
 \|R_\Phi\|_{L^2_{2b}\ForcingSpace_l}
 &\le C_\epsilon e\sqrt\nu\,\|v_0\|_{H_l^2},\\
 \|R_d\|_{L^2_{2b}\ForcingSpace_l}
 &\le C_\epsilon eL^{-2/3}
          (\nu^{13/24}+\nu^{2/3})\|v_0\|_{H_l^2}
 \le C_{\epsilon,\ell_0} e\sqrt\nu\,\|v_0\|_{H_l^2},
\end{align*}
where the last inequality uses $\nu\le1$ and $L\ge\ell_0$. By the
uniform bound on the projection, we get
\[
 \|g\|_{L^2_{2b}\ForcingSpace_l}
 \lesssim_{\epsilon,\ell_0}\|F\|_{L^2_{2b}\ForcingSpace_l}
                 +e\sqrt\nu\,\|v_0\|_{H_l^2}.
\]

\emph{Step 3. The correction.} By the common range property $g(t)\in\mathscr Q_l$. Lemma~\ref{rw19:zero} gives
\[
 \|e^{2bt}\mathcal G_l(w)\|_{L^2_t}\le C_\epsilon\|g\|_{L^2_{2b}\ForcingSpace_l}.
\]
Write $(\partial_t+A_0)w=q_b:=g+(A_0-A_t)w$. By \eqref{engfr:increment},
\begin{align*}
 \|q_b\|_{L^2_b\ForcingSpace_l}
 &\le \|g\|_{L^2_{2b}\ForcingSpace_l}
 +Ce\sup_{x\ge0}\big[e^{-\epsilon x}(x^{3/4}+x)\big]\,
        \|e^{2bt}\mathcal G_l(w)\|_{L^2_t}\\
 &\le C_\epsilon\|g\|_{L^2_{2b}\ForcingSpace_l}.
\end{align*}
To apply the flat estimate, approximate $q_b$ in $L^2_b\ForcingSpace_l$ by smooth-in-time solenoidal forces $q_b^m$ in $H_l\cap\ForcingSpace_l$ as in Lemma~\ref{rw19:tail}.
For the axisymmetric components $(A,C,H)$ of $q_b^m$, the forcing terms in~\eqref{engax:time} satisfy
\[
 S+S_c=\|Lr(A,H)\|_s+\|(1+Lr)C\|_s
 \lesssim\|(A,C,H)\|_{\ForcingSpace_l}.
\]
Here the components in the last norm are interpreted in the cylindrical frame.
For the flat zero-data responses $w^m$, angular summation of~\eqref{engax:time} and~\eqref{engb:flat} now gives
\[
 \|e^{bt}w^m\|_{L^\infty\VelocitySpace_l}
 +\nu^{-1/2}\|e^{bt}\mathcal G_l(w^m)\|_{L^2_t}
 \lesssim\nu^{-1/2}\|q_b^m\|_{L^2_b\ForcingSpace_l}.
\]
Since $q_b^m$ are smooth in time with values in $H_l$, the semigroup formula gives $w^m(t)\in\mathscr D_l$. The same bound holds for differences. Thus $w^m$ converge in $L^2_b\mathscr V_l$, and their derivatives $q_b^m-A_0w^m$ converge in $L^2_b\ForcingSpace_l$. The limit has zero trace at $t=0$ by Lions--Magenes and equals $w$ by Lemma~\ref{der:energyunique} for the flat coefficients. Hence
\[
 \|e^{bt}w\|_{L^\infty\VelocitySpace_l}
 \le C_\epsilon\nu^{-1/2}\|g\|_{L^2_{2b}\ForcingSpace_l}.
\]
Since $w(0)=0$ and $h(0)=v_0$, adding the two bounds, we complete the proof.
\end{proof}

\begin{proof}[Proof of Proposition~\ref{seriesII:main}]
\emph{Step 1. The estimate for one frequency.} Fix $\nu_0$ and
$\epsilon$ as at the beginning of this section. With $s=1/2$,
let $C_{\rm coord}$ be the uniform constant bounding the coefficient
differences and their angular derivatives in $L^\infty$ by
$C_{\rm coord}e_T$ in Lemma~\ref{rw15:coords}. Decrease $e_*$ to
meet the frozen estimates, $C_{\rm coord}e_*\le e_s$ in
Proposition~\ref{rw16:main}, and the contraction condition
$C_\epsilon e_*\le1/2$ of Lemma~\ref{rw19:zero}.
These choices depend only on $\ell_0$. In the following modal norms we use $(0,\infty)$ with the extended coefficients and force. At high frequencies, solve first on $[0,R]$ for $R>T$. Proposition~\ref{rw16:main} gives uniqueness on each common subinterval, so the solutions agree on overlaps. Its estimates pass to $R\to\infty$ by monotone convergence.
We use the orthonormal basis $L_z^{-1/2}e^{ilz}$, $l\in\ell_0\mathbb Z$. For each $l\ne0$, let
\[
 a_l=\|e^{bt}v_l\|_{L^\infty \VelocitySpace_l},\quad
 d_l=\sqrt\nu\|e^{2bt}\nabla_l v_l\|_{L^2\VelocitySpace_l},\quad
 h_l=\|v_l(0)\|_{H_l^2}+\nu^{-1/2}\|F_l\|_{L^2_{2b}\ForcingSpace_l}.
\]
If $\nu L^2\le2$, by Lemma~\ref{rw19:initial} and the first term $\nu\|\nabla_lv\|_{\VelocitySpace_s}$ of $\mathcal G_l$, we have
\[
 a_l+d_l\le a_l+\nu^{-1/2}\|e^{2bt}\mathcal G_l(v_l)\|_{L^2_t}
 \le Ch_l.
\]
If $\nu L^2>2$, by Lemma~\ref{rw15:coords}, the coefficients satisfy the assumptions of Proposition~\ref{rw16:main}. Since $2b\le c_s\nu L^2$, by \eqref{enghw:target} with $\gamma=2b$, we have
\[
 a_l+d_l\le\|e^{2bt}v_l\|_{L^\infty \VelocitySpace_l}
       +\sqrt{\nu}\|e^{2bt}\nabla_l v_l\|_{L^2 \VelocitySpace_l}\le Ch_l .
\]

\emph{Step 2. Summation.} The constants in both estimates are uniform in $l$, and the coefficients are independent of $z$. By Parseval's identity in $z$ and Tonelli's theorem in $t$, we get
\begin{align*}
 \|e^{bt}V\|_{L^\infty\VelocitySpace}^2
 &\le \sum_{l\ne0}\operatorname*{ess\,sup}_{t\ge0} e^{2bt}\|v_l(t)\|_{\VelocitySpace_l}^2
 =\sum_{l\ne0}a_l^2,\\
 \nu\|e^{2bt}\nabla V\|_{L^2\VelocitySpace}^2
 &=\nu\sum_{l\ne0}\int_0^\infty e^{4bt}\|\nabla_l v_l(t)\|_{\VelocitySpace_l}^2dt
 =\sum_{l\ne0}d_l^2 .
\end{align*}
By Parseval's identity for the data and the triangle inequality in $\ell_l^2$, we have
\[
 \Big(\sum_{l\ne0}h_l^2\Big)^{1/2}
 \le C\left(\|V_{\rm in}\|_{H^2}
             +\nu^{-1/2}\|e^{2bt}F\|_{L^2\ForcingSpace}\right).
\]
In particular, since $(h_l)\in\ell^2$, the tails of $\sum_{l\ne0} L_z^{-1/2}v_l e^{ilz}$ converge to zero in both norms on the left-hand side of~\eqref{evol:estimate}. The sum has zero axial mean and the given Fourier coefficients at $t=0$. Therefore, we obtain
\[
 \|(a_l)\|_{\ell^2}+\|(d_l)\|_{\ell^2}
 \le\sqrt2\,\|(a_l+d_l)\|_{\ell^2}\le C\,\|(h_l)\|_{\ell^2},
\]
which proves~\eqref{evol:estimate}.

\emph{Step 3. The equation for the sum.} At fixed $\nu>0$ there
are only finitely many frequencies with $\nu L^2\le2$. Their pressures
belong to $L^2(0,T;H^1(D))$ by the projection formula at the beginning
of this section and Lemma~\ref{rw15:domain}. For the remaining modes,
Poincar\'e's inequality with the mean taken over $D_1=\{1/2<r<1\}$
gives
\[
 \|p_l\|_{L^2(D)}
 \lesssim\|D_{\PlanePoint}p_l\|_2+\|p_l\|_{L^2(D_1)}
 \lesssim_{\ell_0}\|\nabla_l p_l\|_{\ForcingSpace_l},
\]
since the axial entry on the right controls
$L^2\|r^{1/2}p_l\|_2$. By \eqref{enghw:estimate} we have
\[
 \sum_{\nu L^2>2}\|p_l\|_{L_t^2L^2(D)}^2
 \lesssim_{\ell_0}\nu\sum_{\nu L^2>2}h_l^2<\infty .
\]
Set $p_0=0$ for the zero axial mode. The pressure series converges in $L^2(0,T;L^2(\mathcal O))$.
For each $l\ne0$, the terms $r^{-1/2}L v_l$ in the velocity norm and the dual estimate in Lemma~\ref{der:energyunique} give
\begin{align*}
 L\sup_{0\le t\le T}\|v_l(t)\|_2+L\sqrt\nu\|\nabla_l v_l\|_{L^2(0,T;L^2)}
 &\le a_l+d_l,\\
 \|F_l\|_{H^{-1}(D)}
 &\lesssim\|(F_l)_h\|_2+\|r^{1/2}(F_l)_3\|_2
 \lesssim_{\ell_0}\|F_l\|_{\ForcingSpace_l}.
\end{align*}
In the first line modal continuity in $L^2$ upgrades the essential supremum to a supremum. Consequently the velocity series converges in $C([0,T];L^2)\cap L^2(0,T;H^1_0)$, and the force series in $L^2(0,T;H^{-1}(\mathcal O))$. Thus
\[
 V(0)=V_{\rm in},\quad P_0V=0,\quad \operatorname{div}V=0,\quad V|_{\partial D\times\mathbb T_{L_z}}=0.
\]
To pass to the equation, let $A=A(t,\PlanePoint)$ denote any
coefficient in the diffusion or pressure term. For almost every $t$,
\begin{align*}
 \|(D_{\PlanePoint}A)\varphi\|_{L^2(\mathcal O)}
 &\le\|D_{\PlanePoint}A\|_{L^4(D)}
         \|\varphi\|_{L^2_zL^4(D)}
 \lesssim\|A\|_{W^{1,4}(D)}\|\varphi\|_{H^1(\mathcal O)},\\
 \|A\varphi\|_{H^1_0(\mathcal O)}
 &\lesssim\|A\|_{W^{1,4}(D)}\|\varphi\|_{H^1_0(\mathcal O)} .
\end{align*}
For a tail $U$ of the velocity series and the corresponding pressure
tail $P$, integration by parts gives
\[
 \|A\partial_i\partial_j U\|_{L^2_t H^{-1}}
 +\|A\partial_i P\|_{L^2_t H^{-1}}
 \lesssim\|A\|_{L^\infty_tW^{1,4}(D)}
   \big(\|\nabla U\|_{L^2_tL^2}+\|P\|_{L^2_tL^2}\big).
\]
The right-hand side tends to zero. The equations for the partial sums
therefore give convergence of the time derivatives in $L^2_tH^{-1}$
and the asserted equation for $V$.

Lemma~\ref{der:energyunique} yields uniqueness for each velocity mode in this energy class. In particular the zero mode with zero force and initial value vanishes, and the solution is independent of the extension beyond $T$. For the difference of two pressures we obtain $\mathsf H\nabla_l(p_l-\widetilde p_l)=0$. Multiplication by $M$ on $H^{-1}(D)$ gives $\nabla_l(p_l-\widetilde p_l)=0$, leaving only an additive function of time at $l=0$.
\end{proof}

\clearpage

\proofpart{Nonlinear stability and sharpness}{part:nonlinear}{%
The axial mean transports the basic profile. We follow this transport in the cross-section and apply Proposition~\ref{seriesII:main} to the fluctuations. We then return to the fixed pipe to measure the displacement of the profile.}

\section[Mean transport in moving coordinates]{The nonlinear estimates in moving coordinates}\label{engnl:section}
In this section, we derive the nonlinear estimates in coordinates adapted to the mean crossflow. Let $h=u-U_P$ be the perturbation in physical variables. For a field $f$ on the pipe of period $L_z$, we write
\[
 P_0f=L_z^{-1}\int_0^{L_z} f\,dz,\qquad P_{\ne}f=f-P_0f .
\]
If $h$ is independent of $z$, its transverse part $h_h$ still transports the basic profile, and the corresponding term in the equation for $h_3$ is
\[
 -h_h\cdot\nabla W(\PhysicalPoint)=2\PhysicalPoint\cdot h_h,\qquad W(\PhysicalPoint)=1-|\PhysicalPoint|^2,\quad \PhysicalPoint\in D .
\]
Thus, a small crossflow can displace the profile appreciably over a time interval of length $\nu^{-1}$; see Section~\ref{intro:mechanisms}. To account for this transport, we introduce coordinates that follow the axial mean of the crossflow. In these coordinates, the remaining linear shear acts only on the nonzero axial modes.

\subsection{Coordinates, energies and traces}

We derive the a priori estimates on compact intervals of smooth
physical existence, with the energy coordinates of
Proposition~\ref{rw22:restart}. Spatial estimates involving the
dissipation are understood at almost every time. Lemma~\ref{rw04:approx}
will remove the initial smoothness assumption.

\paragraph{The change of variables.}
We denote the physical position by $(\PhysicalPoint,z)$ and the new position by $(\PlanePoint,z)$. They are related by $\PhysicalPoint=\CoordinateMap(\tau,\PlanePoint)=\PlanePoint-\eta(\tau,\PlanePoint)$, where $\CoordinateMap$ fixes the unit circle, and the two time variables satisfy $d\tau/dt=a>0$. When $t$ is used as the time variable, we write $\CoordinateMap(t,\PlanePoint)$ for $\CoordinateMap(\tau(t),\PlanePoint)$, so that $\CoordinateMap_t=a\CoordinateMap_\tau$. For a scalar $f$, $D_{\PlanePoint} f=\nabla_{\PlanePoint} f$ denotes the column gradient in the two transverse variables, and for the map $\CoordinateMap$ we set $(D_{\PlanePoint}\CoordinateMap)_{ij}=\partial_{\PlanePoint_j}\CoordinateMap_i$. We write $D_{\PlanePoint}^k$ for the tensor of transverse derivatives of order $k$ and $\partial_j=\partial_{\PlanePoint_j}$; the same conventions apply to $D_{\PhysicalPoint}$ in physical coordinates. We define
\[
 B=D_{\PlanePoint}\CoordinateMap=I-D_{\PlanePoint}\eta,\qquad A=B^{-1},\qquad
 J=\det A,\qquad G=AA^{\mathsf T},\qquad C=JB .
\]
In particular, $d\PhysicalPoint=J^{-1}\,d\PlanePoint$. For a physical field $F$, we write
$F^\sharp(t,\PlanePoint,z)=F(t,\CoordinateMap(t,\PlanePoint),z)$, and we define the new unknown $U=(U_h,U_3)$ by
\[
 u_h^\sharp=CU_h,\qquad u_3^\sharp=aW(\PlanePoint)+JU_3,\qquad
 U=(v,\zeta)+V,\quad (v,\zeta)=P_0U,\quad V=P_{\ne}U .
\]
Thus, $U_3$ measures the deviation from the evolving profile $aW(\PlanePoint)$, while the displacement $\eta$ describes the coordinates themselves. At $t=0$, we take $\CoordinateMap=\PlanePoint$ and $a=1$, so that $U(0)=h_0$.

The factors $C$ and $J$ are chosen so that incompressibility is preserved. Indeed, by the chain rule and the definition of $C$, we have
\[
 (D_{\PhysicalPoint}\phi)^\sharp=A^{\mathsf T}D_{\PlanePoint}\phi^\sharp,\qquad J^{-1}AC=AB=I .
\]
Let $\phi$ be a smooth test function supported away from the wall. Changing variables by $d\PhysicalPoint=J^{-1}\,d\PlanePoint$ and using that $J^{-1}aW$ is independent of $z$, we get
\begin{align*}
 \int_{\mathcal O}u\cdot\nabla\phi\,d\PhysicalPoint\,dz
 &=\int_{\mathcal O}\big[
       U_h\cdot D_{\PlanePoint}\phi^\sharp+(U_3+J^{-1}aW)\partial_z\phi^\sharp\big]\,d\PlanePoint\,dz\\
 &=-\int_{\mathcal O}\operatorname{div}_{\PlanePoint,z} U\,\phi^\sharp\,d\PlanePoint\,dz .
\end{align*}
Integrating by parts before changing variables, we also have
\[
 \int_{\mathcal O}u\cdot\nabla\phi\,d\PhysicalPoint\,dz
 =-\int_{\mathcal O}(\operatorname{div}_{\PhysicalPoint,z}u)^\sharp\,\phi^\sharp\,J^{-1}\,d\PlanePoint\,dz .
\]
Since $\phi$ is arbitrary, we conclude that
\[
 (\operatorname{div}_{\PhysicalPoint,z}u)^\sharp=J\operatorname{div}_{\PlanePoint,z}U .
\]
On the wall, $W=0$ and $C,J$ are invertible, which gives $U|_{\partial D}=0$.

\paragraph{The pressure in the pulled-back kinetic energy.}
We set \(\mathcal C=\operatorname{diag}(C,J)\). Since the pulled-back fluctuation is \(\mathcal CV\) and \(d\PhysicalPoint=J^{-1}d\PlanePoint\), the physical
\(L^2\) inner product of two pulled-back fluctuations is computed with the matrix \(\mathsf M=J^{-1}\mathcal C^{\mathsf T}\mathcal C\). By \(C=JB\) and \(G^{-1}=B^{\mathsf T}B\), we have
\begin{align*}
 \mathsf M&=J^{-1}\operatorname{diag}(J^2B^{\mathsf T}B,J^2)
      =J\operatorname{diag}(G^{-1},1),\\
 \mathsf M\mathsf H&=J\operatorname{diag}(G^{-1},1)\,(aJ)^{-1}\operatorname{diag}(G,1)=a^{-1}I .
\end{align*}
Let \(V\) be a solenoidal fluctuation with zero normal trace. Since \(a\) is independent of \(\PlanePoint,z\), integrating by parts, we get
\[
 \int_{\mathcal O}(\mathsf H\nabla p)\cdot\mathsf M V\,d\PlanePoint\,dz
 =a^{-1}\int_{\mathcal O}\nabla p\cdot V\,d\PlanePoint\,dz=0 .
\]
The same identity
determines the weight matrix in the energy uniqueness argument of Part~II.

\paragraph{The drift of the physical profile.}
We write $\InverseCoordinateMap(t,\PhysicalPoint)=\CoordinateMap(t,\cdot)^{-1}(\PhysicalPoint)$ for the inverse map, and set
\[
 c=(\partial_t\InverseCoordinateMap)^\sharp,\qquad d_*=(\Delta_{\PhysicalPoint}\InverseCoordinateMap)^\sharp ,
\]
where $\Delta_{\PhysicalPoint}$ acts on the two transverse variables. For a scalar field $F(t,\PhysicalPoint,z)=F^\sharp(t,\InverseCoordinateMap(t,\PhysicalPoint),z)$, the chain rule gives
\begin{align*}
 (\partial_t F)^\sharp&=\partial_t F^\sharp+c\cdot D_{\PlanePoint}F^\sharp,\\
 (\Delta_{\PhysicalPoint} F)^\sharp&=G:D_{\PlanePoint}^2F^\sharp+d_*\cdot D_{\PlanePoint}F^\sharp .
\end{align*}
Taking $F=\PhysicalPoint_j$, for which $\partial_tF=\Delta_{\PhysicalPoint}F=0$ and $F^\sharp=\CoordinateMap_j$, we get
\[
 Bc=-\CoordinateMap_t,\qquad Bd_*=-G:D_{\PlanePoint}^2\CoordinateMap .
\]
Moreover, by $Au_h^\sharp=ACU_h=J(v+V_h)$, we have
\[
 (u_h\cdot D_{\PhysicalPoint}F)^\sharp=(Au_h^\sharp)\cdot D_{\PlanePoint}F^\sharp=J(v+V_h)\cdot D_{\PlanePoint}F^\sharp .
\]
Thus, the transverse drift in the velocity equation, after division by $a$, is
\[
 a^{-1}(c-\nu d_*+Au_h^\sharp)=\gamma+(J/a)V_h,\qquad
 \gamma=a^{-1}(c-\nu d_*+Jv).
\]
Multiplying the definition of $\gamma$ by $aB$ and using $JB=C$, we see how a prescribed $\gamma$ determines the displacement:
\[
 aB\gamma=-\CoordinateMap_t+\nu G:D_{\PlanePoint}^2\CoordinateMap+Cv .
\]

It remains to choose $\gamma$ and $a$ so that the axial equation contains no mean source generated by the profile $aW$. We write $r=|\PlanePoint|$ and $g=\operatorname{tr}G$. Since $u_3^\sharp=aW+JU_3$, $\partial_t=a\partial_\tau$, $D_{\PlanePoint}W=-2\PlanePoint$, $D_{\PlanePoint}^2W=-2I$ and the prescribed force is $4\nu e_3$, the profile contributes to the axial equation, after division by $a$, the source
\[
 a^{-1}\big[\partial_t(aW)+a\gamma\cdot D_{\PlanePoint}(aW)-\nu G:D_{\PlanePoint}^2(aW)-4\nu\big]
 =a_\tau W-2a\PlanePoint\cdot\gamma+2\nu g-4\nu/a .
\]
Since $W=1-r^2$, this source vanishes if and only if
\[
 a_\tau(1-r^2)-2a\PlanePoint\cdot\gamma+2\nu g-4\nu/a=0 .
\]
Taking $\PlanePoint=0$, we get $a_\tau=4\nu/a-2\nu g(0)$, where $g(0)$ denotes the value of $g$ at the center at time $\tau$. Substituting this value of $a_\tau$, we obtain
\[
 \PlanePoint\cdot\gamma=\tfrac{\nu}{a}\big[g(\PlanePoint)-g(0)+(g(0)-2/a)r^2\big].
\]
Let $\mathcal T g(\PlanePoint)=\int_0^1 D_{\PlanePoint}g(q\PlanePoint)\,dq$. Since
\[
 \PlanePoint\cdot\mathcal T g(\PlanePoint)=\int_0^1 \frac d{dq}g(q\PlanePoint)\,dq=g(\PlanePoint)-g(0),\qquad \PlanePoint\cdot\PlanePoint=r^2,
\]
the following choice solves the equation and is smooth across the center
for smooth $g$. The bounds for energy coordinates are given in
Lemma~\ref{rw04:coeff}.
\begin{equation}\label{engnl:gauge}
 \begin{aligned}
 a_\tau&=4\nu/a-2\nu g(0),\\
 \gamma&=\tfrac{\nu}{a}\,[\mathcal T g+(g(0)-2/a)\PlanePoint],\\
 \eta_\tau-\tfrac{\nu}{a}G:D_{\PlanePoint}^2\eta&=B\gamma-Cv/a .
 \end{aligned}
\end{equation}
The third equation is the identity for $aB\gamma$ above, where $\CoordinateMap_t=-a\eta_\tau$ and $D_{\PlanePoint}^2\CoordinateMap=-D_{\PlanePoint}^2\eta$. The part of the drift that contains $V_h$ still acts on the profile. It contributes
\[
 (J/a)V_h\cdot D_{\PlanePoint}(aW)=-2J\PlanePoint\cdot V_h
\]
to the fluctuation equation before division by $J$.

\paragraph{The three energies.}
We write $w=r^{-1/2}$ and $\Omega=\PlanePoint^\perp\cdot D_{\PlanePoint}=\partial_\theta$, acting on each Cartesian component. All time norms below are taken over the common coordinate interval $[0,T]$. We recall that the two parts of the initial datum have the sizes
$\delta_a=\|P_0h_0\|_{H^2}$ and $\delta_n=\|P_{\ne}h_0\|_{H^2}$.
The velocity norm $\VelocitySpace$ and the force norm $\ForcingSpace$ in Proposition~\ref{eng:linear} involve different derivatives.
On $D\times\mathbb T$ they are defined by
\[
 \|f\|_{\ForcingSpace}=\|(w(1,\Omega,r\partial_z)f_h,wr\partial_z f_3)\|_2,
 \quad
 \|f\|_{\VelocitySpace}=\|((w/r)(\Omega^2,r\partial_z,r^2\partial_z^2)f_h,
    w(1,\Omega,r\partial_z)\partial_z f_3)\|_2 .
\]
Here and below, a tuple inside a norm denotes the square root of the sum of the squared norms of its entries. For example, the horizontal part of $\|f\|_{\ForcingSpace}^2$ equals
$\|wf_h\|_2^2+\|w\Omega f_h\|_2^2+\|wr\partial_z f_h\|_2^2$.
Before applying $P_{\ne}$ to a product we use the same expression as a
seminorm on arbitrary fields. It retains the horizontal mean and ignores
the axial component of the mean. On $P_{\ne}f$ it is the norm of Part~II.
With $F_0(\tau)=\|V(\tau)\|_{\VelocitySpace}$ and $F_1(\tau)=\|\nabla V(\tau)\|_{\VelocitySpace}$, we define
\[
 E_3(T)=\sup_{0\le\tau\le T} e^{b\tau}F_0(\tau)
  +\sqrt{\nu}\left(\int_0^T e^{4b\tau}F_1(\tau)^2\,d\tau\right)^{1/2},
 \qquad b=\epsilon\sqrt\nu .
\]
The first term of $E_3$ measures the decay of the fluctuation. The second term measures the accumulated dissipation and supplies the time-integrable factor in the nonlinear estimates. The weight $e^{b\tau}$ reflects the decay of the nonzero axial modes on the time scale $\nu^{-1/2}$.

The axial mean $(v,\zeta)$ depends only on $\PlanePoint$. For a function on the disk, we set
\[
 A_s(f)=\|w(1,\Omega)f\|_2,\quad
 I_s(f)=\|f\|_2+\|w\Omega D_{\PlanePoint} f\|_2,\quad
 B_s(f)=\|f\|_2+\|w(1,\Omega)D_{\PlanePoint}^2f\|_2 .
\]
Here and below, $s=1/2$. The energies of the axial mean are
\begin{align*}
 E_2&=\|I_s(v)\|_{L^\infty}+\nu^{-1/2}\|A_s(v_\tau)\|_{L^2}
                   +\sqrt\nu\|w(1,\Omega)D_{\PlanePoint}^2v\|_{L^2_\tau L^2},\\
 E_2^*&=E_2+\|\zeta\|_{L^\infty H^1}+\sqrt\nu\|\zeta\|_{L^2H^2}.
\end{align*}
Thus, $E_2$ measures the transverse mean $v$, while $E_2^*$ also includes the axial remainder $\zeta$. The energy $E_1$ measures the deformation of the coordinate map and the change of the amplitude $a$, and it is defined by
\begin{align*}
 E_1={}&\nu^{-1}\|(1,w\Omega)D_{\PlanePoint}\eta_\tau\|_{L^\infty L^2}
 +\nu^{-1/2}\|w(1,\Omega)D_{\PlanePoint}^2\eta_\tau\|_{L^2 L^2}\\
 &+\|(\eta,(1,w\Omega)D_{\PlanePoint}^3\eta)\|_{L^\infty L^2}
 +\sqrt\nu\|(\eta,w(1,\Omega)D_{\PlanePoint}^4\eta)\|_{L^2 L^2}\\
 &+\|a-1\|_{L^\infty}+\sqrt\nu\|a-1\|_{L^2}.
\end{align*}
The factor $\nu^{-1}$ in front of $\eta_\tau$ already appears at the initial time. Since $G=I$, $g=2$, $a=1$ and $\eta=0$ at $\tau=0$, \eqref{engnl:gauge} gives
\[
 \mathcal Tg=0,\qquad \gamma(0)=0,\qquad \eta_\tau(0)=-v(0),\qquad
 \nu^{-1}\|D_{\PlanePoint}\eta_\tau(0)\|_2=\nu^{-1}\|D_{\PlanePoint}v(0)\|_2\lesssim\delta_a/\nu .
\]
At $T=0$ we evaluate all supremum terms at their continuous initial
traces and set the integral terms equal to zero.

\begin{lemma}[Initial traces in the energy spaces]\label{rw04:init}
For solenoidal $H^2$ data satisfying the no-slip condition, the energies at the initial time, where the coordinate map is the identity, satisfy
\begin{equation}\label{engnl:init}
 E_1(0)\lesssim\delta_a/\nu,\qquad E_2^*(0)\lesssim\delta_a,
 \qquad E_3(0)\lesssim\delta_n .
\end{equation}
\end{lemma}
\begin{proof}
We first prove that $\|f\|_{\VelocitySpace}\lesssim\|f\|_{H^2}$. Fix $2<p<4$ and let $q=2p/(p-2)$, so that $1/2=1/p+1/q$. By H\"older's inequality and the Sobolev embedding $H^1(D)\hookrightarrow L^q(D)$, we have, on each disk slice,
\[
 \|w\|_{L^p(D)}^p=2\pi\int_0^1r^{1-p/2}\,dr=\frac{4\pi}{4-p},\qquad
 \|wb\|_{L^2(D)}\le\|w\|_{L^p(D)}\|b\|_{L^q(D)}
                \lesssim\|b\|_{H^1(D)}.
\]
For the horizontal components, by $\Omega=r e_\theta\cdot D_{\PlanePoint}$ and
$\partial_\theta e_\theta=-e_r$, we get
\[
 \frac{\Omega^2 f}{r}
 =r(e_\theta\otimes e_\theta):D_{\PlanePoint}^2 f-e_r\cdot D_{\PlanePoint} f.
\]
The remaining entries of $\|f\|_{\VelocitySpace}$ are bounded pointwise by $rw|\nabla^2f|+w|\nabla f|$. Integrating the slice bound in $z$ and using $rw=r^{1/2}\le1$, we obtain
\[
 \|f\|_{\VelocitySpace}\lesssim\|rw\nabla^2 f\|_2+\|w\nabla f\|_2
 \lesssim\|f\|_{H^2}.
\]
If $P_0 f=0$, by the axial Poincar\'e inequality and $w\ge1$, we also have
\[
 \ell_0\|f\|_2\le\|\partial_z f\|_2\le\|w\partial_z f\|_2\le\|f\|_{\VelocitySpace} .
\]

At $T=0$, all time integrals vanish and the coordinate map is the identity, so that
\[
 (v(0),\zeta(0))=P_0h_0,\quad V(0)=P_{\ne}h_0,\quad
 \eta_\tau(0)=-v(0),\quad \eta(0)=0,\quad a(0)=1 .
\]
By $w|\Omega D_{\PlanePoint}v(0)|\le r^{1/2}|D_{\PlanePoint}^2v(0)|$ and the bound for $\|f\|_{\VelocitySpace}$, we get
\begin{align*}
 E_1(0)&=\nu^{-1}\|(1,w\Omega)D_{\PlanePoint}v(0)\|_2\lesssim\nu^{-1}\|v(0)\|_{H^2}\lesssim\frac{\delta_a}{\nu},\\
 E_2^*(0)&=I_s(v(0))+\|\zeta(0)\|_{H^1}\lesssim\delta_a,\\
 E_3(0)&=\|V(0)\|_{\VelocitySpace}\lesssim\|P_{\ne}h_0\|_{H^2}=\delta_n .
\end{align*}
This completes the proof of \eqref{engnl:init}.
\end{proof}

In the trace estimates below, we write $H^{i,j}=H^i(\mathbb T_\theta;H^j(\mathbb T_z))$ for the tangential Sobolev spaces on a circle $r=\mathrm{const}$, and
$d\mu=w^2r\,dr=dr$.

\begin{lemma}[Angular products and radial traces]\label{rw04:traces}
Suppose $P_0V=0$, $\operatorname{div}V=0$ and $V|_{r=1}=0$. For $Z=V,\nabla V$,
\begin{equation}\label{engnl:tang}
 \|Z\|_{L^2_\mu H^{1,1}}+\|\partial_z Z\|_{L^2_\mu H^{1,0}}
 +\|r\partial_z^2 Z\|_{L^2_\mu L^2}
 +\|r^{-1}\Omega Z_h\|_{L^2_\mu H^{1,0}}\lesssim\|Z\|_{\VelocitySpace}.
\end{equation}
\begin{equation}\label{engnl:trace}
 \|V\|_{L^\infty_r H^{1,1}}+\|\partial_zV\|_{L^\infty_r H^{1,0}}
 +\|r\partial_z V\|_{L^\infty_r H^{0,1}}\lesssim F_1 .
\end{equation}
Moreover, the radial velocity $V_r=e_r\cdot V_h$ satisfies the stronger bound
\begin{equation}\label{rw04:radial}
 \sup_{0<r<1}\big(\|V_r(r)\|_{H^{1,0}}
                  +r^{1/2}\|\partial_zV_r(r)\|_2\big)\lesssim F_0 .
\end{equation}
\end{lemma}
\begin{proof}
\emph{Step 1. Tangential norms.}
Fix $r$. Taking the supremum in $\theta$ of the first factor and the supremum in $z$ of the second factor, we have
\[
 \iint |f(\theta,z)g(\theta,z)|^2\,d\theta\,dz
 \le \left(\int\sup_\theta |f(\theta,z)|^2\,dz\right)
       \left(\int\sup_z |g(\theta,z)|^2\,d\theta\right).
\]
By the one-dimensional Sobolev embedding in each factor, we obtain
\[
 \|fg\|_2\lesssim\|f\|_{H^{1,0}}\|g\|_{H^{0,1}},
 \qquad H^{1,1}\hookrightarrow L^\infty .
\]
For the mixed derivative, we expand $f=\sum_{n,l}f_{n,l}(r)e^{i(n\theta+lz)}$. Since $w^2n^2l^2=(wn^2/r)(wrl^2)$, the Cauchy--Schwarz inequality gives
\[
 \|w\Omega\partial_z f\|_2^2
 \le\|(w/r)\Omega^2 f\|_2\,\|wr\partial_z^2f\|_2 .
\]
This bounds the horizontal components of $\Omega\partial_zZ$, while $w\Omega\partial_z Z_3$ is part of $\|Z\|_{\VelocitySpace}$. Since $\Omega Z_h$ has zero angular mean and $P_0Z=0$, the Poincar\'e inequalities in $\theta$ and in $z$ give
\begin{align*}
 \|r^{-1}\Omega Z_h\|_{L^2_\mu H^{1,0}}&\le\sqrt{2}\|r^{-1}\Omega^2 Z_h\|_{L^2_\mu L^2},\\
 \|Z\|_{L^2_\mu H^{1,1}}&\le(1+\ell_0^{-2})^{1/2}\|\partial_z Z\|_{L^2_\mu H^{1,0}} .
\end{align*}
This proves \eqref{engnl:tang}.

\emph{Step 2. Wall traces controlled by $F_1$.}
Let $f$ be a field with values in a Hilbert space such that $f(1)=0$. By $f(r)=-\int_r^1\partial_rf(y)\,dy$ and the Cauchy--Schwarz inequality in $dy=d\mu$, we have
\begin{align*}
 \|f(r)\|&\le(1-r)^{1/2}\|\partial_r f\|_{L^2(dr)},\\
 r\|f(r)\|&\le\int_r^1y\|\partial_rf(y)\|\,dy\le\|r\partial_r f\|_{L^2(dr)} .
\end{align*}
The wall values of $V$ and of its tangential derivatives vanish. We apply the first bound to $V$ in $H^{1,1}$ and to $\partial_z V$ in $H^{1,0}$, and the second bound to $\partial_z^2 V$ in $L^2_{\theta,z}$. Since $\partial_r=e_r\cdot D_{\PlanePoint}$ and multiplication by $e_r$ is bounded on these spaces, by \eqref{engnl:tang} with $Z=\nabla V$, we get
\begin{align*}
 &\|V\|_{L^\infty_r H^{1,1}}+\|\partial_zV\|_{L^\infty_r H^{1,0}}+\|r\partial_z^2V\|_{L^\infty_rL^2}\\
 &\quad\le\|\partial_rV\|_{L^2_\mu H^{1,1}}+\|\partial_z\partial_rV\|_{L^2_\mu H^{1,0}}
        +\|r\partial_z^2\partial_rV\|_{L^2_\mu L^2}\lesssim\|\nabla V\|_{\VelocitySpace}=F_1 .
\end{align*}
Together with $r\le1$, this gives \eqref{engnl:trace}.

\emph{Step 3. Radial velocity traces controlled by $F_0$.}
Let $V_\theta=e_\theta\cdot V_h$. By $\partial_\theta e_\theta=-e_r$, we have $e_\theta\cdot\Omega V_h=\partial_\theta V_\theta+V_r$, so that the divergence condition becomes
\[
 \partial_r V_r=-r^{-1}(V_r+\partial_\theta V_\theta)-\partial_zV_3
              =-r^{-1}e_\theta\cdot\Omega V_h-\partial_z V_3.
\]
By the first bound of Step~2 for $V_r$ in $H^{1,0}$ and \eqref{engnl:tang} with $Z=V$, we get
\[
 \sup_{0<r<1}\|V_r(r)\|_{H^{1,0}}
 \lesssim\|r^{-1}\Omega V_h\|_{L^2_\mu H^{1,0}}+\|\partial_zV_3\|_{L^2_\mu H^{1,0}}\lesssim F_0 .
\]
For the axial derivative, we set $\psi=\partial_z V_r$, $\LogRadius=\log r$ and $g_1(\LogRadius)=r^{1/2}\psi(r)$. Applying $\partial_z$ to the divergence identity and using $\partial_{\LogRadius}=r\partial_r$, we get
\[
 \partial_{\LogRadius}g_1=\tfrac12g_1-r^{1/2}e_\theta\cdot\Omega\partial_z V_h
                          -r^{3/2}\partial_z^2V_3 .
\]
For $\LogRadius_0\le0$, averaging $g(\LogRadius_0)=g(\LogRadius)+\int_{\LogRadius}^{\LogRadius_0}g'$ over $\LogRadius\in[\LogRadius_0-1,\LogRadius_0]$ and using the Cauchy--Schwarz inequality, we have
\[
 \|g\|_{L^\infty(-\infty,0]}\le\|g\|_{L^2}+\|g'\|_{L^2} .
\]
Taking $g=g_1$ and using $\|g_1\|_{L^2(d\LogRadius)}=\|\psi\|_{L^2(dr)}$, we obtain
\begin{align*}
 \sup_{0<r<1} r^{1/2}\|\psi(r)\|_{L^2_{\theta,z}}
 &\le \tfrac32\|\psi\|_{L^2(dr\,d\theta\,dz)}
      +\|e_\theta\cdot\Omega\partial_z V_h\|_{L^2(dr\,d\theta\,dz)}
      +\|r\partial_z^2V_3\|_{L^2(dr\,d\theta\,dz)}\\
 &\lesssim F_0 .
\end{align*}
Here the last inequality follows from \eqref{engnl:tang} with $Z=V$ and $\psi=e_r\cdot\partial_z V_h$. This completes the proof of \eqref{rw04:radial}.
\end{proof}

For coefficients on the disk, we write $\mathcal C(c)=\sup_r\|c(r)\|_{H^1_\theta}$.

\begin{lemma}[Disk embeddings and coordinate coefficients]\label{rw04:coeff}
For functions on the disk, the following bounds hold at $s=1/2$:
\begin{equation}\label{engnl:mean-embedding}
 \|w D_{\PlanePoint} f\|_2+\|wD_{\PlanePoint}\Omega f\|_2\lesssim I_s(f),\qquad
 \mathcal C(f)\lesssim\|f\|_{H^1}+\|w(1,\Omega)D_{\PlanePoint} f\|_2.
\end{equation}
If $E_1\le k_0$ for a sufficiently small absolute constant $k_0$, then the matrices $A,B,C,G$, the scalar $J$ and their inverses are bounded in $\mathcal C$, and their first spatial derivatives are bounded by $CE_1$ in the same norm. Moreover, the drift satisfies
\[
 \mathcal C(\gamma)+\|D_{\PlanePoint}\gamma\|_{L^2_\mu H^1_\theta}\le C\nu E_1.
\]
\end{lemma}
\begin{proof}
\emph{Step 1. Proof of \eqref{engnl:mean-embedding}.} For an angular Fourier mode $f_m(r)e^{im\theta}$, we have
\[
 (\partial_1\pm i\partial_2)(f_m e^{im\theta})
   =e^{i(m\pm1)\theta}(f_m'\mp m f_m/r).
\]
The components of order $m\pm1\ne0$ are bounded by $\|w\Omega D_{\PlanePoint}f\|_2$. The component of order zero arises only from $m=\pm1$. For $m=1$, we write $f_1=rh$, so that the components of order two and of order zero are $rh'$ and $2h+rh'$, respectively. We choose $r_0\in[1/2,1]$ with
$|h(r_0)|\lesssim\|f_1\|_{L^2(r\,dr)}$ and set $u=h-h(r_0)$. For $0<\rho<r_0$, integrating by parts, we get
\[
 \int_\rho^{r_0}|u|^2\,dr
 =-\rho|u(\rho)|^2-2\Re\int_\rho^{r_0}r\bar u h'\,dr
 \le 2\|u\|_{L^2(\rho,r_0)}\|rh'\|_{L^2(\rho,r_0)} .
\]
Letting $\rho\downarrow0$, we obtain $\|u\|_{L^2(0,r_0)}\le2\|rh'\|_{L^2(dr)}$. For $r\in[r_0,1]$, we have
\[
 |u(r)|\le\int_{r_0}^r|h'(y)|\,dy\le\|rh'\|_{L^2(r_0,1)}(r_0^{-1}-1)^{1/2}\le2\|rh'\|_{L^2(r_0,1)} .
\]
Therefore, $\|u\|_{L^2(0,1)}\le4\|rh'\|_{L^2(dr)}$, and
\[
 \|2h+rh'\|_{L^2(dr)}\le2\|u\|_{L^2(0,1)}+2|h(r_0)|+\|rh'\|_{L^2(dr)}
 \le C\big(\|rh'\|_{L^2(dr)}+\|f_1\|_{L^2(r\,dr)}\big).
\]
The case $m=-1$ follows by complex conjugation. This proves the bound for $\|wD_{\PlanePoint}f\|_2$. By $\partial_1\Omega=\Omega\partial_1+\partial_2$ and $\partial_2\Omega=\Omega\partial_2-\partial_1$, we have
\[
 D_{\PlanePoint}\Omega f=\Omega D_{\PlanePoint}f+(\partial_2f,-\partial_1f),\qquad
 \|wD_{\PlanePoint}\Omega f\|_2\le\|w\Omega D_{\PlanePoint}f\|_2+\|wD_{\PlanePoint}f\|_2\lesssim I_s(f) .
\]
For the radial supremum, we choose
$r_b\in[1/2,1]$ with $\|f(r_b)\|_{H^1_\theta}\lesssim\|f\|_{H^1(D)}$ and get
\[
 \|f(r)-f(r_b)\|_{H^1_\theta}
 \le\int_0^1\|e_r\cdot D_{\PlanePoint} f(y)\|_{H^1_\theta}\,dy
 \lesssim\|w(1,\Omega)D_{\PlanePoint} f\|_2 .
\]

\emph{Step 2. The coefficients.} Applying \eqref{engnl:mean-embedding} to $D_{\PlanePoint}\eta$ and $D_{\PlanePoint}^2\eta$, we obtain
\[
 \mathcal C(D_{\PlanePoint}\eta)+\mathcal C(D_{\PlanePoint}^2\eta)
              +\|w(1,\Omega)D_{\PlanePoint}^3\eta\|_2\lesssim E_1 .
\]
The matrices $A,B,C,G$ and the scalar $J$ are smooth functions of $D_{\PlanePoint}\eta$ on the range $\|D_{\PlanePoint}\eta\|_\infty<1/2$.
For every such function $M$ whose first three derivatives are bounded on this range, by the chain rule and the product rule, we have
\begin{align*}
 \mathcal C(D_{\PlanePoint} M)&\lesssim\mathcal C(D_{\PlanePoint}^2\eta),\\
 \|w(1,\Omega)D_{\PlanePoint}^2 M\|_2
 &\lesssim \|w(1,\Omega)D_{\PlanePoint}^3\eta\|_2
  +\mathcal C(D_{\PlanePoint}^2\eta)\|w(1,\Omega)D_{\PlanePoint}^2\eta\|_2 .
\end{align*}
For $g=\operatorname{tr}G$, we have $\mathcal C(\mathcal T g)\le\mathcal C(D_{\PlanePoint}g)$. Since $D_{\PlanePoint}\mathcal T g(\PlanePoint)=\int_0^1qD_{\PlanePoint}^2g(q\PlanePoint)\,dq$ and $\Omega$ commutes with dilations, the change of variables $\PlanePoint\mapsto q\PlanePoint$ gives
\[
 \|w(1,\Omega)D_{\PlanePoint}\mathcal T g\|_2
 \le\int_0^1 q\,q^{s-1}\,dq\,\|w(1,\Omega)D_{\PlanePoint}^2 g\|_2
 =\int_0^1 q^s\,dq\,\|w(1,\Omega)D_{\PlanePoint}^2 g\|_2 .
\]
Moreover, by $g(0)-2/a=(g(0)-2)+2(1-a^{-1})$ and $|g(0)-2|\lesssim\|D_{\PlanePoint}\eta\|_\infty$, we have
\[
 |g(0)-2/a|\lesssim \|D_{\PlanePoint}\eta\|_\infty+|a-1|\lesssim E_1 .
\]
Inserting these bounds into the second equation of \eqref{engnl:gauge}, we obtain
\[
 \mathcal C(\gamma)+\|D_{\PlanePoint}\gamma\|_{L^2_\mu H^1_\theta}
 \lesssim\nu\big[\mathcal C(D_{\PlanePoint}g)+\|w(1,\Omega)D_{\PlanePoint}^2g\|_2+|g(0)-2/a|\big]\lesssim\nu E_1 .
\]

\emph{Step 3. The time derivatives.} For later use, we write $K=D_{\PlanePoint}\eta_\tau$. Applying $\partial_\tau$ to $AB=I$ and $J=\det A$ and using $B_\tau=-K$, we get
\[
 A_\tau=AKA,\qquad J_\tau=J\operatorname{tr}(AK),\qquad
 G_\tau=AKG+GK^{\mathsf T}A^{\mathsf T}.
\]
For $M=A,G,J$, we have $w|\Omega M|\le rw|D_{\PlanePoint}M|\lesssim E_1$, so that
\[
 \|w\Omega(MK)\|_2\lesssim\|w\Omega K\|_2+E_1\|K\|_2 .
\]
Since $a_\tau=-2\nu(g(0)-2/a)$ by \eqref{engnl:gauge}, we obtain
\[
 \|(1,w\Omega)(G_\tau,J_\tau)\|_2+|a_\tau|
 \lesssim \|(1,w\Omega)D_{\PlanePoint}\eta_\tau\|_2
          +\nu\big(\|D_{\PlanePoint}\eta\|_\infty+|a-1|\big)
 \lesssim \nu E_1 .
\]
\end{proof}

\subsection{The three nonzero-mode forces}
We set $\mathsf H=(aJ)^{-1}\operatorname{diag}(G,1)$ and $p=P_{\ne}P$, where $P$ denotes the transformed pressure. Applying $P_{\ne}$ to the transformed momentum equation, we obtain the following equation for the fluctuation, with $\operatorname{div}V=0$ and $V|_{\partial D}=0$:
\begin{equation}\label{rw04:nonzero}
 \partial_\tau V+W\partial_zV-2(\PlanePoint\cdot V_h)e_3
 -\frac{\nu}{a}(G:D_{\PlanePoint}^2+\partial_z^2)V+\mathsf H\nabla p=S_c+S_m+Q .
\end{equation}
To derive \eqref{rw04:nonzero}, we set, before the projection,
\[
 \mathscr L=\partial_\tau+W\partial_z+\gamma\cdot D_{\PlanePoint}
   -(\nu/a)(G:D_{\PlanePoint}^2+\partial_z^2)
   +(J/a)(V_h\cdot D_{\PlanePoint}+U_3\partial_z).
\]
Applying the chain rule of the previous subsection to each component of the physical velocity, we get
\[
 \mathscr L(CU_h)+a^{-1}A^{\mathsf T}D_{\PlanePoint}P=0,\qquad
 \mathscr L(JU_3)+a^{-1}\partial_zP-2J\PlanePoint\cdot V_h=0 .
\]
Multiplying by $\operatorname{diag}(C^{-1},J^{-1})$ and using $C^{-1}A^{\mathsf T}=J^{-1}AA^{\mathsf T}=G/J$, we obtain the pressure term $\mathsf H\nabla P$ in \eqref{rw04:nonzero}.
To identify the terms that require the forced evolution estimate, we set
\[
 \Delta_{\PlanePoint,z}=\Delta_{\PlanePoint}+\partial_z^2,\qquad
 \mathcal L_0V=V_\tau+W\partial_z V-2(\PlanePoint\cdot V_h)e_3-\nu\Delta_{\PlanePoint,z}V .
\]
Then \eqref{rw04:nonzero} becomes
\[
 \mathcal L_0V+\nabla p
  =S_c+S_m+Q+
   \nu\big[(G/a-I):D_{\PlanePoint}^2+(a^{-1}-1)\partial_z^2\big]V
      +(I-\mathsf H)\nabla p .
\]
Moving the last two terms to the left-hand side, we recover the equation in Proposition~\ref{eng:linear}. Thus, the three remaining sources, which we estimate in $\ForcingSpace$ below, contain at most one derivative of the velocity.
In the transformed equations below the scalar $h=J\zeta$ denotes the axial mean remainder. The mixed and the quadratic convection terms are
\begin{align}
 S_{m,h}&=-\frac{2J}{a}C^{-1}(V_h\cdot D_{\PlanePoint})(Cv)-\frac h a\partial_zV_h,
       &S_{m,3}&=-\frac h a\partial_z V_3-\frac1a V_h\cdot D_{\PlanePoint}h ,
       \label{rw04:mixed}\\
 Q&=-a^{-1}P_{\ne}[V\cdot\nabla(JV)]
 +\frac Ja\big(A[P_{\ne}(V_h\otimes V_h):D_{\PlanePoint}^2\eta],0\big).&&
 \label{rw04:quad}
\end{align}
Here $(M:D_{\PlanePoint}^2\eta)_j=\sum_{i,k=1}^2 M_{ik}\partial_{ik}\eta_j$. For the coordinate terms, we set
\[
 M_i=A\partial_i(D_{\PlanePoint}\eta),\qquad
 \mathfrak q_\eta=\sum_{i,j}G_{ij}
 \big[\operatorname{tr}(M_iM_j)-\operatorname{tr}M_i\,\operatorname{tr}M_j\big].
\]
The remaining coefficients are determined by the equations for the inverse matrix and its determinant. We write
\[
 \mu=\nu/a,\qquad \mathcal D=\partial_\tau+\gamma\cdot D_{\PlanePoint}-\mu G:D_{\PlanePoint}^2,\qquad f=Cv/a,\qquad L_i=\partial_iB .
\]
By \eqref{engnl:gauge} and $\CoordinateMap=\PlanePoint-\eta$, we have $\mathcal D \CoordinateMap=f$.
Differentiating this equation in $\PlanePoint_k$ and using $\partial_kG=-A L_kG-G L_k^{\mathsf T}A^{\mathsf T}$, we obtain
\begin{align*}
 \mathcal D B &=D_{\PlanePoint} f-BD_{\PlanePoint}\gamma+\mu H_B,\qquad
 (H_B)_{mk}=\sum_{i,j}(\partial_kG_{ij})\partial_{ij}\CoordinateMap_m,\\
 (H_B)_{mk}
 &=-2\sum_{i,j,p,q}A_{ip}(L_k)_{pq}G_{qj}(L_j)_{mi}
 =-2\sum_{q,j}G_{qj}(L_j A L_q)_{mk}.
\end{align*}
The last equality uses the symmetry $(L_k)_{pq}=\partial_k\partial_q\CoordinateMap_p=(L_q)_{pk}$. Applying $\mathcal D$ to $AB=I$, we get
\[
 (\mathcal DA)B+A(\mathcal DB)-2\mu\sum_{i,j}G_{ij}(\partial_iA)(\partial_jB)=0,\qquad \partial_iA=-AL_iA .
\]
The quadratic term in $\mu H_B$ cancels the product term produced by the diffusion, and we obtain
\[
 \mathcal D A=-A(\mathcal D B)A-2\mu\sum_{i,j}G_{ij}A L_i A L_j A
             =(D_{\PlanePoint}\gamma)A-A(D_{\PlanePoint} f)A .
\]
Since $(D_{\PhysicalPoint} P_0u_h)^\sharp=D_{\PlanePoint}(Cv)A$ and $\operatorname{div}P_0u_h=0$, we have
\[
 \operatorname{tr}((D_{\PlanePoint} f)A)=a^{-1}\operatorname{tr}(D_{\PlanePoint}(Cv)A)=0 .
\]
For $J=\det A$, the first two derivatives of the determinant with respect to its matrix argument are
\begin{align*}
 \mathrm d\det(A)[H]/J&=\operatorname{tr}(BH),\\
 \mathrm d^2\det(A)[H,K]/J&=\operatorname{tr}(BH)\operatorname{tr}(BK)
                        -\operatorname{tr}(BH BK).
\end{align*}
Substituting $B\partial_i A=-L_iA$ and $M_i=-A L_i$ and using the cyclic invariance of the trace, we get
\[
 \operatorname{tr}(B\partial_iA)=\operatorname{tr}M_i,\qquad
 \operatorname{tr}(B\partial_iA\,B\partial_jA)=\operatorname{tr}(M_iM_j),\qquad
 \operatorname{tr}(B\mathcal DA)=\operatorname{div}\gamma .
\]
Thus, the quadratic terms add up to $\mu\mathfrak q_\eta$. In dimension two, $C=\operatorname{adj}A=(\operatorname{tr}A)I-A$ is linear in $A$, so that $\mathcal DC=\operatorname{adj}(\mathcal DA)$ and $C^{-1}\operatorname{adj}(\mathcal DA)=\operatorname{adj}((\mathcal DA)B)$. Therefore,
\begin{align*}
 J^{-1}\mathcal D J&=\operatorname{div}\gamma+\mu\mathfrak q_\eta,\\
 C^{-1}\mathcal D C
 &=\operatorname{tr}(B\mathcal D A)I-(\mathcal D A)B
 =(\operatorname{div}\gamma)I-D_{\PlanePoint}\gamma+A D_{\PlanePoint} f .
\end{align*}
For $K=C,J$ and a field $Z$, by the product rule, we have
\[
 K^{-1}\mathcal D(KZ)=\mathcal D Z+K^{-1}(\mathcal D K)Z
     -2\mu K^{-1}\sum_{i,j}G_{ij}(\partial_iK)\partial_j Z .
\]
In the horizontal equation, since $C^{-1}=J^{-1}A$, the term $A D_{\PlanePoint} f\,V_h$ produced by $C^{-1}\mathcal DC$ equals $(J/a)C^{-1}(V_h\cdot D_{\PlanePoint})(Cv)$.
The transport of $Cv$ by $V_h$ contributes the same term, which gives the factor $2$ in \eqref{rw04:mixed}. For the quadratic convection, we have
\begin{align*}
 V\cdot\nabla(CV_h)&=B[V\cdot\nabla(JV_h)]+J(V_h\cdot D_{\PlanePoint} B)V_h,\\
 (V_h\cdot D_{\PlanePoint} B)V_h&=-(V_h\otimes V_h):D_{\PlanePoint}^2\eta ,
\end{align*}
which gives \eqref{rw04:quad}. The remaining coordinate terms are
\begin{align}
 S_{c,h}&=-\gamma\cdot D_{\PlanePoint}V_h+[D_{\PlanePoint}\gamma-(\operatorname{div}_{\PlanePoint}\gamma)I]V_h
        +\frac{2\nu}{a}C^{-1}\sum_{i,j}G_{ij}(\partial_iC)\partial_jV_h,
        \notag\\
 S_{c,3}&=-\operatorname{div}_{\PlanePoint}(\gamma V_3)-\frac{\nu}{a}\mathfrak q_\eta V_3
        +\frac{2\nu}{a}\sum_{i,j}G_{ij}(\partial_i\log J)\partial_jV_3.
        \label{rw04:coordsource}
\end{align}

\begin{lemma}[Products with a coordinate or mean coefficient]\label{node:mean-products}
Under the assumptions of Lemmas~\ref{rw04:traces} and~\ref{rw04:coeff},
the sources \eqref{rw04:coordsource} and \eqref{rw04:mixed} satisfy
\[
 \|S_c\|_{\ForcingSpace}\lesssim\nu E_1F_1,\qquad
 \|S_m\|_{\ForcingSpace}\lesssim (I_s(v)+\|\zeta\|_{H^1})F_1 .
\]
\end{lemma}
\begin{proof}
For a scalar coefficient $k$ on the disk and a vector field $Z$, we set
\[
 c_k(r)=\|k(r)\|_{H^1_\theta},\qquad
 m_Z(r)=\|Z_h(r)\|_{H^{1,0}}+\|r\partial_z Z(r)\|_{L^2_{\theta,z}},\qquad
 |k|_{\mathcal B}=\|c_k\|_{L^2(dr)}.
\]
By the product bound in $H^1_\theta$ and $\partial_z k=0$, we have, at each fixed radius,
\[
 \|(1,\Omega)(kZ_h)\|_{L^2_{\theta,z}}+\|r\partial_z(kZ)\|_{L^2_{\theta,z}}
 \lesssim c_k(r)m_Z(r) .
\]
Integrating in $d\mu=dr$, we obtain
\begin{align*}
 \|kZ\|_{\ForcingSpace}&\lesssim\|c_k m_Z\|_{L^2(dr)},\\
 \|c_k m_Z\|_{L^2(dr)}&\le\mathcal C(k)\|m_Z\|_{L^2(dr)},\qquad
 \|c_k m_Z\|_{L^2(dr)}\le |k|_{\mathcal B}\|m_Z\|_{L^\infty_r}.
\end{align*}
These bounds also apply to matrix coefficients acting separately on the horizontal and axial components. In particular, $\|m_Z\|_{L^2(dr)}\lesssim\|Z\|_{\ForcingSpace}$ gives $\|kZ\|_{\ForcingSpace}\lesssim\mathcal C(k)\|Z\|_{\ForcingSpace}$.

Let $k_1$ and $k_0$ be the coefficients of $D_{\PlanePoint}V$ and $V$ in \eqref{rw04:coordsource}, respectively. By Lemma~\ref{rw04:coeff}, we have
\begin{align*}
 \mathcal C(k_1)&\lesssim\mathcal C(\gamma)+\nu\mathcal C(D_{\PlanePoint} C,D_{\PlanePoint} J)
                    \lesssim\nu E_1,\\
 |k_0|_{\mathcal B}&\lesssim|D_{\PlanePoint}\gamma|_{\mathcal B}
       +\nu\mathcal C(D_{\PlanePoint}^2\eta)|D_{\PlanePoint}^2\eta|_{\mathcal B}
                    \lesssim\nu E_1 .
\end{align*}
By \eqref{engnl:tang} with $Z=\nabla V$ and \eqref{engnl:trace}, we have $\|m_{D_{\PlanePoint}V}\|_{L^2(dr)}+\|m_V\|_{L^\infty_r}\lesssim F_1$. Therefore,
\[
 \|S_c\|_{\ForcingSpace}\lesssim\mathcal C(k_1)\|m_{D_{\PlanePoint}V}\|_{L^2(dr)}+|k_0|_{\mathcal B}\|m_V\|_{L^\infty_r}\lesssim\nu E_1F_1 .
\]

For $S_m$, we set $h=J\zeta$ as in \eqref{rw04:mixed}. By the slice estimate in the proof of Lemma~\ref{rw04:init} and $|w\Omega\zeta|\le rw|D_{\PlanePoint}\zeta|$, we have $A_s(\zeta)\lesssim\|\zeta\|_{H^1(D)}$. Since $v|_{\partial D}=0$, by Lemma~\ref{rw04:coeff}, we get
\begin{align*}
 |D_{\PlanePoint}(Cv)|_{\mathcal B}
 &\lesssim \mathcal C(C)|D_{\PlanePoint}v|_{\mathcal B}
             +\mathcal C(D_{\PlanePoint} C)|v|_{\mathcal B}\lesssim I_s(v),\\
 |h|_{\mathcal B}+\|D_{\PlanePoint}h\|_{L^2(D)}&\lesssim\|\zeta\|_{H^1(D)}.
\end{align*}
The bounded prefactors in \eqref{rw04:mixed} act as multipliers in $\ForcingSpace$. By \eqref{engnl:trace}, we have $\|m_V\|_{L^\infty_r}+\|m_{\partial_z V}\|_{L^\infty_r}\lesssim F_1$, which gives
\[
 \|S_m+a^{-1}(V_h\cdot D_{\PlanePoint}h)e_3\|_{\ForcingSpace}
 \lesssim|D_{\PlanePoint}(Cv)|_{\mathcal B}\|m_V\|_{L^\infty_r}
          +|h|_{\mathcal B}\|m_{\partial_zV}\|_{L^\infty_r}
 \lesssim(I_s(v)+\|\zeta\|_{H^1})F_1 .
\]
For the remaining axial term, the forcing norm involves only $rw\partial_z$. Since $\partial_zh=0$ and $rw\le1$, by \eqref{engnl:trace} and the embedding $H^1_\theta\hookrightarrow L^\infty_\theta$, we have
\[
 \|rw\partial_z(V_h\cdot D_{\PlanePoint}h)\|_2
 \le \|\partial_zV_h\|_{L_{\PlanePoint}^\infty L_z^2}\|D_{\PlanePoint}h\|_{L^2(D)}
 \lesssim F_1\|\zeta\|_{H^1}.
\]
Combining these bounds, we obtain the estimate for $S_m$.
\end{proof}

\begin{lemma}[Quadratic convection in the fluctuation equation]\label{node:quadratic-product}
Under the assumptions of Lemma~\ref{node:mean-products}, the quadratic source \eqref{rw04:quad}
satisfies $\|Q\|_{\ForcingSpace}\lesssim F_0F_1$.
\end{lemma}
\begin{proof}
Since $P_{\ne}$ commutes with the weights, with $\Omega$ and with $\partial_z$, we have $\|P_{\ne}Z\|_{\ForcingSpace}\le\|Z\|_{\ForcingSpace}$. The coefficients in \eqref{rw04:quad} are independent of $z$. By
\[
 V\cdot\nabla(JV)=J(V\cdot\nabla V)+(V_h\cdot D_{\PlanePoint}J)V
\]
and Lemmas~\ref{rw04:coeff} and~\ref{node:mean-products}, we get
\[
 \|Q\|_{\ForcingSpace}\lesssim\|V\cdot\nabla V\|_{\ForcingSpace}+\sum_{\beta,i,j}\|\beta V_iV_j\|_{\ForcingSpace},\qquad
 \mathcal C(\beta)\lesssim1,
\]
where the finitely many coefficients $\beta$ are products of bounded matrices with $D_{\PlanePoint}J$ or $D_{\PlanePoint}^2\eta$.

We write
$\|Z\|_{\mu;i,j}=\|Z\|_{L^2_\mu H^{i,j}}$,
$\|Z\|_{\infty;i,j}=\|Z\|_{L^\infty_rH^{i,j}}$ and $\|Z\|_\mu=\|Z\|_{\mu;0,0}$.
By the angular product estimates and \eqref{engnl:tang}--\eqref{engnl:trace}, we have
\[
 \|\beta V_iV_j\|_{\ForcingSpace}
 \lesssim \mathcal C(\beta)\|V\|_{\infty;1,1}
                  (\|V\|_{\mu;1,1}+\|r\partial_z V\|_\mu)
 \lesssim F_0F_1 .
\]
It remains to estimate the three parts of
\[
 V\cdot\nabla V=V_r\partial_rV+V_\theta\, r^{-1}\Omega V+V_3\partial_zV ,
\]
where the horizontal components are measured with $(1,\Omega,r\partial_z)$ and the axial component with $r\partial_z$.

\emph{Step 1. Radial convection.}
By the product estimates at fixed radius, we have
\begin{align*}
 \|V_r(1,\Omega)\partial_r V_h\|_\mu
   &\lesssim\|V_r\|_{\infty;1,0}\|(1,\Omega)\partial_r V_h\|_{\mu;0,1},\\
 \|(\Omega V_r)\partial_r V_h\|_\mu
   &\lesssim\|\Omega V_r\|_{\infty;0,0}\|\partial_r V_h\|_{\mu;1,1},\\
 \|r\partial_z(V_r\partial_r V_i)\|_\mu
   &\lesssim\|r\partial_zV_r\|_{\infty;0,0}\|\partial_rV_i\|_{\mu;1,1}
       +\|V_r\|_{\infty;1,0}\|r\partial_z\partial_rV_i\|_{\mu;0,1}.
\end{align*}
By \eqref{rw04:radial} and $r\le r^{1/2}$, we have $\|V_r\|_{\infty;1,0}+\|r\partial_zV_r\|_{\infty;0,0}\lesssim F_0$. By $\partial_r=e_r\cdot D_{\PlanePoint}$ and \eqref{engnl:tang} with $Z=\nabla V$, the radially differentiated factors are bounded by $CF_1$. Therefore,
\[
 \|V_r\partial_rV\|_{\ForcingSpace}\lesssim F_0F_1 .
\]

\emph{Step 2. Angular and axial convection.}
In these products, the factor in $L^\infty_r$ is bounded by $CF_1$ by \eqref{engnl:trace}, and the factor in $L^2_\mu$ is bounded by $CF_0$ by \eqref{engnl:tang} with $Z=V$.
For the horizontal angular term, we have
\[
 \|(1,\Omega)(V_\theta\,r^{-1}\Omega V_h)\|_\mu
 \lesssim\|V_\theta\|_{\infty;1,1}\|r^{-1}\Omega V_h\|_{\mu;1,0},
\]
where the term with $\Omega V_\theta$ is estimated by $H^{0,1}\cdot H^{1,0}\subset L^2$ at fixed radius. For $i=1,2,3$, the factor $r$ of the forcing norm cancels the denominator, and we get
\[
 \|r\partial_z(V_\theta\,r^{-1}\Omega V_i)\|_\mu
 \lesssim \|\partial_z V_\theta\|_{\infty;1,0}\|\Omega V_i\|_{\mu;0,1}
           +\|V_\theta\|_{\infty;1,1}\|\Omega\partial_z V_i\|_\mu .
\]
The remaining products satisfy
\begin{align*}
 \|(1,\Omega)(V_3\partial_zV_h)\|_\mu
 &\lesssim\big(\|V_3\|_{L^\infty}+\|\Omega V_3\|_{\infty;0,1}\big)
                    \|\partial_zV_h\|_{\mu;1,0},\\
 \|r\partial_z(V_3\partial_zV_i)\|_\mu
 &\lesssim\|V_3\|_{L^\infty}\|r\partial_z^2V_i\|_\mu
          +\|r\partial_zV_3\|_{\infty;0,1}\|\partial_zV_i\|_{\mu;1,0}.
\end{align*}
Therefore, we have
\[
 \|V_\theta\, r^{-1}\Omega V\|_{\ForcingSpace}+\|V_3\partial_zV\|_{\ForcingSpace}\lesssim F_0F_1 .
\]
Combining these bounds with the estimate for $\beta V_iV_j$, we obtain $\|Q\|_{\ForcingSpace}\lesssim F_0F_1$.
\end{proof}

\begin{lemma}[Products in the forcing norm]\label{rw04:products}
Under the assumptions of Lemmas~\ref{rw04:traces} and~\ref{rw04:coeff}, the sources in \eqref{rw04:nonzero} satisfy, at almost every time,
\begin{equation}\label{engnl:space}
 \|S_c\|_{\ForcingSpace}\lesssim\nu E_1 F_1,\quad
 \|S_m\|_{\ForcingSpace}\lesssim(I_s(v)+\|\zeta\|_{H^1})F_1,\quad
 \|Q\|_{\ForcingSpace}\lesssim F_0F_1.
\end{equation}
With $\WeightedTimeNorm{F}{2b}{\ForcingSpace}=\|e^{2b\tau}F\|_{L^2(0,T;\ForcingSpace)}$, we obtain
\begin{align*}
 \WeightedTimeNorm{S_c}{2b}{\ForcingSpace}&\lesssim\sqrt\nu E_1 E_3,\\
 \WeightedTimeNorm{S_m}{2b}{\ForcingSpace}+\WeightedTimeNorm{Q}{2b}{\ForcingSpace}
 &\lesssim\nu^{-1/2}(E_2^*+E_3)E_3.
\end{align*}
\end{lemma}
\begin{proof}
The three bounds in \eqref{engnl:space} follow from Lemmas~\ref{node:mean-products} and~\ref{node:quadratic-product}. By the definitions of the energies and $e^{b\tau}\ge1$, we have
\[
 \|e^{2b\tau}F_1\|_{L^2}\le \nu^{-1/2}E_3,\qquad
 \|F_0\|_{L^\infty}\le E_3,\qquad
 \big\|I_s(v)+\|\zeta\|_{H^1}\big\|_{L^\infty_\tau}\le E_2^* .
\]
Taking the $L^2_\tau$ norm of $e^{2b\tau}F_1$ and the supremum in $\tau$ of the other factors, we obtain
\begin{align*}
 \WeightedTimeNorm{S_c}{2b}{\ForcingSpace}
 &\lesssim\nu E_1\|e^{2b\tau}F_1\|_{L^2}\le\sqrt\nu E_1E_3,\\
 \WeightedTimeNorm{S_m}{2b}{\ForcingSpace}+\WeightedTimeNorm{Q}{2b}{\ForcingSpace}
 &\lesssim(E_2^*+E_3)\|e^{2b\tau}F_1\|_{L^2}\le\nu^{-1/2}(E_2^*+E_3)E_3 .
\end{align*}
Proposition~\ref{eng:linear} contributes a further factor $\nu^{-1/2}$. Thus the triangle inequality gives
\[
 \nu^{-1/2}\WeightedTimeNorm{S_c+S_m+Q}{2b}{\ForcingSpace}
 \lesssim \left(E_1+\frac{E_2^*+E_3}{\nu}\right)E_3 .
\]
\end{proof}

\subsection{Reynolds stresses, mean Stokes and displacement}

Let $R=P_0(V_h\otimes V_h)$, $R_3=P_0(V_hV_3)$,
$\pi=P_0P$ and $\mathcal D=\partial_\tau+\gamma\cdot D_{\PlanePoint}-(\nu/a)G:D_{\PlanePoint}^2$.
For a scalar or vector field $q$, by $\operatorname{div}V=0$ and the axial periodicity, we have, componentwise,
\[
 P_0(V\cdot\nabla q_i)
 =\sum_{j=1}^2\partial_jP_0(q_i V_j)+P_0\partial_z(q_iV_3)
 =\sum_{j=1}^2\partial_jP_0(q_i V_j).
\]
Applying this identity to the averaged convection with $q=CV_h$ and $q=JV_3$ and using that the shear terms have zero axial mean and $P_0(\zeta\partial_zq)=0$, we obtain
\[
 \mathcal D(Cv)+a^{-1}A^{\mathsf T}D_{\PlanePoint}\pi=-(J/a)\operatorname{div}(CR),
 \qquad \mathcal D(J\zeta)=-(J/a)\operatorname{div}(JR_3).
\]

\begin{lemma}[Divergence of the Reynolds stresses]\label{rw04:reynolds}
Under the assumptions of Lemma~\ref{rw04:traces},
\[
 A_s(\operatorname{div}R)+\|\operatorname{div}R_3\|_2\lesssim F_0F_1.
\]
\end{lemma}
\begin{proof}
Integrating by parts in $z$ and using $\operatorname{div}V=0$, we get, for $i=1,2,3$,
\[
 \operatorname{div}_{\PlanePoint} P_0(V_hV_i)=P_0(V_h\cdot D_{\PlanePoint}V_i+V_3\partial_zV_i).
\]
For $i=1,2$, by the Cauchy--Schwarz inequality in $z$ and the estimate of the three products in the proof of Lemma~\ref{node:quadratic-product}, we have
\[
 A_s(\operatorname{div}R)\lesssim\|w(1,\Omega)(V\cdot\nabla V_h)\|_2\lesssim F_0F_1 .
\]
For $i=3$, since $P_0(V_3\partial_zV_3)=\tfrac12P_0\partial_z(V_3^2)=0$, we have
\[
 \operatorname{div}R_3=P_0(V_r\partial_rV_3)+P_0(r^{-1}V_\theta\Omega V_3) .
\]
By \eqref{rw04:radial} and \eqref{engnl:tang}, the radial part satisfies
\[
 \|P_0(V_r\partial_rV_3)\|_{L^2(D)}\lesssim\sup_r\|V_r\|_{H^{1,0}}\|\partial_rV_3\|_{L^2_\mu L^2}\lesssim F_0F_1 .
\]
For the angular part, we set $k=\Omega V_3$. By \eqref{engnl:tang},
$k\in H^1((0,1);L^2_{\theta,z})$ and
$k/r=e_\theta\cdot D_{\PlanePoint}V_3\in L^2(dr\,d\theta\,dz)$.
Thus $k(0)=0$. By the Cauchy--Schwarz and Hardy inequalities, we get
\[
 \int_0^1\frac{\|k(r)\|_2^2}{r}\,dr
 \le\|k\|_{L^2(dr)}\|k/r\|_{L^2(dr)}
 \le2\|k\|_{L^2(dr)}\|\partial_rk\|_{L^2(dr)}
 \lesssim F_0F_1.
\]
Since $V_\theta|_{r=1}=0$, we have $\|V_\theta(r)\|_{H^{1,0}}^2=-\int_r^1\partial_y\|V_\theta(y)\|_{H^{1,0}}^2\,dy$. Therefore, by the Cauchy--Schwarz inequality in $z$ and the embedding
$H^1_\theta(L^2_z)\hookrightarrow L^\infty_\theta(L^2_z)$, we obtain
\begin{align*}
 \sup_r\|V_\theta(r)\|_{H^{1,0}}^2
 &\le 2\|V_\theta\|_{L^2_\mu H^{1,0}}
             \|\partial_rV_\theta\|_{L^2_\mu H^{1,0}}\lesssim F_0F_1,\\
 \|P_0(V_\theta\Omega V_3/r)\|_{L^2(D)}^2
 &\lesssim \sup_r\|V_\theta(r)\|_{H^{1,0}}^2
            \int_0^1\|\Omega V_3(r)\|_2^2\,\frac{dr}{r}
 \lesssim (F_0 F_1)^2 .
\end{align*}
This completes the proof of the lemma.
\end{proof}

\begin{lemma}[Weighted disk Stokes estimate]\label{rw04:stokes}
Let $v$ solve $\partial_\tau v-\nu\Delta v+D_{\PlanePoint}\pi=f$ on $D$, with $\operatorname{div}v=0$, zero wall values and $v(0)\in H^2\cap H^1_0$. With $E_2$ as above and $\Pi=\nu^{-1/2}\|A_s(D_{\PlanePoint}\pi)\|_{L^2}$, we have
\[
 E_2+\Pi\lesssim \|v(0)\|_{H^2}+\nu^{-1/2}\|A_s(f)\|_{L^2}.
\]
The constant is independent of the time interval and of the viscosity.
\end{lemma}
\begin{proof}
\emph{Step 1. The unweighted estimate.}
We set $\sigma=\nu\tau$, $\pi_*=\pi/\nu$ and $f_*=f/\nu$, so that $\partial_\sigma v-\Delta v+D_{\PlanePoint}\pi_*=f_*$.
Let $J_0\PlanePoint=\PlanePoint^\perp$. Since $\Omega$ commutes with $\Delta$, $\operatorname{div}(\Omega v-J_0v)=\Omega\operatorname{div}v$ and
$(\Omega-J_0)D_{\PlanePoint}\pi_*=D_{\PlanePoint}\Omega\pi_*$, both
\[
 (b,p_b,F_b)=(v,\pi_*,f_*)\qquad\text{and}\qquad
 (b,p_b,F_b)=(\Omega v-J_0v,\,\Omega\pi_*,\,\Omega f_*-J_0f_*)
\]
satisfy
\[
 \partial_\sigma b-\Delta b+D_{\PlanePoint}p_b=F_b,\qquad \operatorname{div}b=0,\qquad b|_{\partial D}=0 .
\]
Let $A_D$ denote the disk Stokes operator. Taking the $L^2$ inner product with $A_Db$, we get
\[
 \tfrac12\partial_\sigma\|D_{\PlanePoint}b\|_2^2+\|A_Db\|_2^2
   =(F_b,A_Db)\le\tfrac12\|A_Db\|_2^2+\tfrac12\|F_b\|_2^2.
\]
Integrating in $\sigma$ and using Lemma~\ref{engaux:stokes} at each time and
$\partial_\sigma b=\mathbb P F_b-A_Db$, we obtain
\[
 \|D_{\PlanePoint}b\|_{L^\infty L^2}+\|D_{\PlanePoint}^2b,\partial_\sigma b,D_{\PlanePoint}p_b\|_{L^2L^2}
 \lesssim \|D_{\PlanePoint}b(0)\|_2+\|F_b\|_{L^2L^2}.
\]
To justify the differentiated equation with these data, set
$R_h=\exp(hJ_0)$ and $T_hv(\PlanePoint)=R_{-h}v(R_h\PlanePoint)$.
The Stokes system and the zero trace are invariant under $T_h$, with
$p(\PlanePoint)$ replaced by $p(R_h\PlanePoint)$. For
$\delta_h=(T_h-I)/h$ the preceding estimate thus applies to
$b=\delta_hv$, and
\[
 \|D_{\PlanePoint}\delta_hv(0)\|_2\lesssim\|v(0)\|_{H^2},\qquad
 \|w\delta_h f_*\|_2\le\|w(\Omega-J_0)f_*\|_2 .
\]
Indeed, $T_h-I=\int_0^h T_y(\Omega-J_0)\,dy$ and $w$ is radial.
Passing weakly to the limit gives the unweighted bounds for
$b=(\Omega-J_0)v$ and its pressure gradient.

\emph{Step 2. The weighted pressure.}
It remains to insert the weight $w$, which is bounded away from the axis. Let $\chi$ be a cutoff supported in $|\PlanePoint|<3/4$ and equal to one on $|\PlanePoint|<1/2$, and set
\[
 p_f=\Delta_{\mathbb R^2}^{-1}\operatorname{div}(\chi F_b) .
\]
Since $\Delta p_b=\operatorname{div}F_b$, the function $p_b-p_f$ is harmonic on $|\PlanePoint|<1/2$. By interior estimates and $\int_0^{1/3}r^{1-2s}\,dr<\infty$, we have
\[
 \|wD_{\PlanePoint}(p_b-p_f)\|_{L^2(|\PlanePoint|<1/3)}
 \lesssim\|D_{\PlanePoint}(p_b-p_f)\|_{L^\infty(|\PlanePoint|<1/3)}
 \lesssim\|D_{\PlanePoint}p_b\|_{L^2(D)}+\|F_b\|_2 .
\]
To bound $D_{\PlanePoint}p_f$ and the localized heat terms, we decompose the plane into the dyadic annuli
$D_i=\{2^{-i-1}<|\PlanePoint|<2^{-i}\}$, $i\in\mathbb Z$.
Let $T$ be an operator which is bounded on $L^2$ and whose kernel is bounded by $C|\PlanePoint-\PlanePoint'|^{-2}$ (in the operator norm in time, where appropriate). For $|i-j|\ge2$ we have $|\PlanePoint-\PlanePoint'|\gtrsim2^{-\min(i,j)}$ on $D_i\times D_j$ and $|D_i|\asymp2^{-2i}$. Hence
\begin{align*}
 \|1_{D_i}T1_{D_j}\|_{2\to2}
 &\lesssim 2^{2\min(i,j)}|D_i|^{1/2}|D_j|^{1/2}
 \lesssim 2^{-|i-j|},\\
 \|1_{D_i}w^{\pm1}Tw^{\mp1}1_{D_j}\|_{2\to2}
 &\lesssim 2^{\pm s(i-j)-|i-j|}\le 2^{-(1-s)|i-j|}.
\end{align*}
For $|i-j|\le1$, the weights are comparable on $D_i\cup D_j$, and the same bound follows from the $L^2$ bound for $T$. By the Schur test for the matrix $(2^{-(1-s)|i-j|})_{i,j}$, we have
\[
 \|w^{\pm1}Tw^{\mp1}g\|_2^2
 =\sum_i\|1_{D_i}w^{\pm1}Tw^{\mp1}g\|_2^2
 \lesssim\sum_i\Big(\sum_j2^{-(1-s)|i-j|}\|1_{D_j}g\|_2\Big)^2
 \lesssim\|g\|_2^2 .
\]
Thus, $T$ is bounded with both weights. Taking $T=D_{\PlanePoint}\Delta^{-1}\operatorname{div}$ and using the bound for $p_b-p_f$, we obtain
\[
 \|wD_{\PlanePoint}p_b\|_{L^2L^2}\lesssim\|D_{\PlanePoint}b(0)\|_2+\|wF_b\|_{L^2L^2} .
\]

\emph{Step 3. The localized heat equation.}
Let $\chi_1$ be a cutoff supported in the inner disk and equal to one on a smaller disk, and set $h=\chi_1 b$. Then
\[
 (\partial_\sigma-\Delta)h=
 \chi_1(F_b-D_{\PlanePoint}p_b)-2D_{\PlanePoint}\chi_1\cdot D_{\PlanePoint}b-(\Delta\chi_1)b=:H_b .
\]
Since $w\lesssim1$ on the supports of $D_{\PlanePoint}\chi_1$ and $\Delta\chi_1$, by the unweighted estimate for $b$ and the Poincar\'e inequality, we have
\[
 \big\|w\big(2D_{\PlanePoint}\chi_1\cdot D_{\PlanePoint}b+(\Delta\chi_1)b\big)\big\|_{L^2L^2}
 \lesssim\|D_{\PlanePoint}b\|_{L^2L^2}
 \lesssim\|D_{\PlanePoint}^2b\|_{L^2L^2}
 \lesssim\|D_{\PlanePoint}b(0)\|_2+\|F_b\|_{L^2L^2} .
\]
Let $K_t(\PlanePoint)=(4\pi t)^{-1}e^{-|\PlanePoint|^2/(4t)}$ be the planar heat kernel. By the scaling relation $K_t(\PlanePoint)=t^{-1}K_1(\PlanePoint/\sqrt t)$ and the substitution $t=|\PlanePoint|^2t'$, we get
\[
 \int_0^\infty |D_{\PlanePoint}^2K_t(\PlanePoint)|\,dt+
 \left(\int_0^\infty |D_{\PlanePoint}K_t(\PlanePoint)|^2\,dt\right)^{1/2}\lesssim |\PlanePoint|^{-2}.
\]
For $\xi\ne0$, the unweighted $L^2$ bounds follow by Plancherel from
\[
 \left|\frac{\xi_i\xi_j}{i\omega+|\xi|^2}\right|\le1,\qquad
 \int_0^\infty|\xi|^2 e^{-2t|\xi|^2}\,dt=\tfrac12 .
\]
Applying the weighted bound of Step~2 to these kernels, we obtain
\[
 \|wD_{\PlanePoint}^2 h\|_{L^2_\sigma L^2}\lesssim\|wD_{\PlanePoint}h(0)\|_2+\|wH_b\|_{L^2L^2} .
\]
For the forced gradient at a fixed time $\sigma$, by duality, we have
\begin{align*}
 \left|\int_0^\sigma (H_b(y),D_{\PlanePoint}e^{(\sigma-y)\Delta}g)\,dy\right|
 &\le\|wH_b\|_{L^2L^2}\,
       \|w^{-1}D_{\PlanePoint}e^{t\Delta}g\|_{L^2(t>0;L^2)}
 \lesssim\|wH_b\|_{L^2L^2}\|w^{-1}g\|_2 .
\end{align*}
The initial part $e^{\sigma\Delta}D_{\PlanePoint}h(0)$ is bounded in the weighted norm, uniformly in $\sigma$, by the same argument, since $\sup_{t>0}|K_t(\PlanePoint)|\lesssim|\PlanePoint|^{-2}$.

\emph{Step 4. Conclusion.}
The initial value $v_0=v(0)$ satisfies
\[
 \|wD_{\PlanePoint}(\Omega v_0-J_0v_0)\|_2\lesssim\|wD_{\PlanePoint}v_0\|_2+\|rwD_{\PlanePoint}^2v_0\|_2\lesssim\|v_0\|_{H^2} .
\]
We combine the estimates for $b=v$ and $b=\Omega v-J_0v$ and recover $\partial_\sigma b$ from its equation. Since $d\sigma=\nu\,d\tau$ and $f_*=f/\nu$, we have
\[
 \sqrt\nu\|w(1,\Omega)D_{\PlanePoint}^2v\|_{L^2_\tau L^2}=\|w(1,\Omega)D_{\PlanePoint}^2v\|_{L^2_\sigma L^2},\qquad
 \|w(1,\Omega)f_*\|_{L^2_\sigma L^2}=\nu^{-1/2}\|A_s(f)\|_{L^2_\tau} ,
\]
and the remaining terms of $E_2$ and $\Pi$ transform in the same way. This completes the proof of the lemma.
\end{proof}

\begin{lemma}[Estimate for the mean flow]\label{rw04:mean}
If $E_1\le k_0$ with $k_0$ sufficiently small, then the averaged equations imply
\begin{equation}\label{engnl:mean}
 E_2^*+\Pi\le C\delta_a+C\nu^{-1}(E_2^2+E_3^2).
\end{equation}
\end{lemma}
\begin{proof}
\emph{Step 1. The transverse mean.} We set $L_0v=\partial_\tau v-\nu\Delta v+D_{\PlanePoint}\pi$.
By $C^{-1}=A/J$, $\mu=\nu/a$ and the product rule, the averaged horizontal equation becomes
\begin{align*}
 L_0v={}&\nu(G/a-I):D_{\PlanePoint}^2v+(I-G/(aJ))D_{\PlanePoint}\pi-\gamma\cdot D_{\PlanePoint}v\\
 &+[D_{\PlanePoint}\gamma-(\operatorname{div}\gamma)I]v
       +2\mu\sum_{i,j}G_{ij}C^{-1}(\partial_iC)\partial_jv\\
 &-a^{-1}A[D_{\PlanePoint}(Cv)]v-a^{-1}A\operatorname{div}(CR).
\end{align*}
For the last term, with the divergence taken row by row, by
$C=JB$, $AB=I$ and $\partial_j B_{mk}=-\partial_{jk}\eta_m$, we have
\begin{align*}
 \big[A(\partial_j C)R_{\cdot j}\big]_i
  &=(\partial_j J)R_{ij}
      -J\sum_{m,k}A_{im}R_{kj}\partial_{jk}\eta_m,\\
 A\operatorname{div}(CR)
  &=J\operatorname{div}R+\sum_j A(\partial_j C)R_{\cdot j}
   =\operatorname{div}(JR)-JA(R:D_{\PlanePoint}^2\eta).
\end{align*}
The last term involves the same contraction as the horizontal fluctuation source in \eqref{rw04:quad}, with $P_0$ in place of $P_{\ne}$.
As in Lemma~\ref{rw04:products}, we write $|b|_{\mathcal B}=A_s(b)$. The product inequality on the disk gives $|kg|_{\mathcal B}\lesssim\mathcal C(k)|g|_{\mathcal B}$.
By $v|_{\partial D}=0$ and \eqref{engnl:mean-embedding}, we have
\[
 \mathcal C(v)+|D_{\PlanePoint}v|_{\mathcal B}\lesssim I_s(v),\qquad
 \mathcal C(D_{\PlanePoint}v)+|D_{\PlanePoint}^2v|_{\mathcal B}\lesssim B_s(v).
\]
On each compact interval of smooth physical existence, $\pi$ is the
composition of the physical mean pressure with $\CoordinateMap$. After
fixing the additive constant, $\pi\in C_\tau H^2(D)$ since
$\eta\in C_\tau H^3(D)$. Thus $A_s(D_{\PlanePoint}\pi)\lesssim
\|\pi\|_{H^2(D)}$ by the disk slice estimate, so $\Pi$ is finite before
absorption. By Lemma~\ref{rw04:coeff}, we have
\begin{align*}
 |(I-G/(aJ))D_{\PlanePoint}\pi|_{\mathcal B}
   &\lesssim E_1 A_s(D_{\PlanePoint}\pi),\\
 |\nu(G/a-I):D_{\PlanePoint}^2v|_{\mathcal B}
   +|\gamma\cdot D_{\PlanePoint}v|_{\mathcal B}
   +|(D_{\PlanePoint}\gamma)v|_{\mathcal B}
   &\lesssim\nu E_1 B_s(v),\\
 \mu\sum_{i,j}|G_{ij}C^{-1}(\partial_i C)\partial_jv|_{\mathcal B}
   &\lesssim\nu E_1 B_s(v),\\
 |A[D_{\PlanePoint}(Cv)]v|_{\mathcal B}+|A\operatorname{div}(CR)|_{\mathcal B}
   &\lesssim I_s(v)B_s(v)+F_0F_1.
\end{align*}
For the stress term in the last line, we used the identity for $A\operatorname{div}(CR)$, Lemma~\ref{rw04:reynolds} and the bound
\[
 |R|_{\mathcal B}
 \lesssim\|V\|_{L^\infty_r H^{1,1}}\|V\|_{L^2_\mu H^{1,0}}
 \lesssim F_1F_0 ,
\]
which follows from the axial averaging and \eqref{engnl:trace}.

Next, we take the $L^2_\tau$ norm. Since $v|_{\partial D}=0$, we have $\|v\|_{L^2(D)}\lesssim\|D_{\PlanePoint}^2v\|_2$, and therefore
\[
 \|A_s(D_{\PlanePoint}\pi)\|_{L^2_\tau}=\sqrt\nu\,\Pi,\qquad \sqrt\nu\|B_s(v)\|_{L^2_\tau}\lesssim E_2 .
\]
The quadratic terms satisfy
\begin{align*}
 \|I_s(v)B_s(v)\|_{L^2_\tau}
    &\le \|I_s(v)\|_{L^\infty_\tau}\|B_s(v)\|_{L^2_\tau}
      \lesssim \nu^{-1/2}E_2^2,\\
 \|F_0F_1\|_{L^2_\tau}
    &\le \|F_0\|_{L^\infty_\tau}\|e^{2b\tau}F_1\|_{L^2_\tau}
      \le \nu^{-1/2}E_3^2 .
\end{align*}
Summing up, we obtain
\[
 \|A_s(L_0v)\|_{L^2_\tau}
 \lesssim\sqrt\nu E_1(\Pi+E_2)+\nu^{-1/2}(E_2^2+E_3^2).
\]
Applying Lemma~\ref{rw04:stokes} with the force $L_0v$ and using $\|v(0)\|_{H^2}\lesssim\delta_a$, we get
\[
 E_2+\Pi\le C\delta_a+CE_1(E_2+\Pi)+C\nu^{-1}(E_2^2+E_3^2).
\]

\emph{Step 2. The axial remainder.} The function $h=J\zeta$ solves the heat equation with the forcing
\[
 H=(\partial_\tau-\nu\Delta)h
   =\nu(G/a-I):D_{\PlanePoint}^2h-\gamma\cdot D_{\PlanePoint} h-(J/a)\operatorname{div}(JR_3).
\]
By Lemma~\ref{rw04:coeff}, the first two terms satisfy
\[
 \|\nu(G/a-I):D_{\PlanePoint}^2h-\gamma\cdot D_{\PlanePoint} h\|_{L^2(D)}\lesssim\nu E_1\|h\|_{H^2} .
\]
For the stress term, by the product rule and Lemma~\ref{rw04:reynolds}, we have
\begin{align*}
 \|R_3\|_{L^2(D)}
 &\le L_z^{-1/2}\|V_hV_3\|_{L^2(D\times\mathbb T)}
 \lesssim F_1F_0,\\
 \|\operatorname{div}(JR_3)\|_{L^2(D)}
 &\le \|J\|_\infty\|\operatorname{div}R_3\|_2
       +\|D_{\PlanePoint}J\|_\infty\|R_3\|_2\lesssim F_1F_0 .
\end{align*}
Taking the $L^2$ inner product of the equation for $h$ with $-\Delta h$ and using Young's inequality, we get
\[
 \tfrac12\partial_\tau\|D_{\PlanePoint} h\|_2^2+\tfrac\nu2\|\Delta h\|_2^2
     \le (2\nu)^{-1}\|H\|_2^2 .
\]
Since $h|_{\partial D}=0$, we have $\|h\|_{H^2}\lesssim\|\Delta h\|_2$ by elliptic regularity. Integrating in $\tau$, we obtain
\begin{align*}
 \|h\|_{L^\infty H^1}+\sqrt\nu\|h\|_{L^2H^2}
 &\le C\delta_a+C\nu^{-1/2}\|H\|_{L^2L^2}\\
 &\le C\delta_a+CE_1\sqrt\nu\|h\|_{L^2H^2}+C\nu^{-1}E_3^2 .
\end{align*}

\emph{Step 3. Conclusion.} Taking $k_0$ small enough so that $CE_1\le1/2$, we get
\begin{align*}
 E_2+\Pi&\le C\delta_a+C\nu^{-1}(E_2^2+E_3^2),\\
 \|h\|_{L^\infty H^1}+\sqrt\nu\|h\|_{L^2H^2}&\le C\delta_a+C\nu^{-1}E_3^2 .
\end{align*}
To return from $h$ to $\zeta=Kh$, where $K=J^{-1}$, we use $\|K\|_\infty+\|D_{\PlanePoint} K\|_\infty+\|D_{\PlanePoint}^2 K\|_2\lesssim1$ from Lemma~\ref{rw04:coeff} and the embedding $H^2(D)\hookrightarrow L^\infty(D)$, which give
\[
 \|D_{\PlanePoint}^2(Kh)\|_2\le
 \|K\|_\infty\|D_{\PlanePoint}^2h\|_2+2\|D_{\PlanePoint}K\|_\infty\|D_{\PlanePoint}h\|_2
 +\|D_{\PlanePoint}^2K\|_2\|h\|_\infty\lesssim\|h\|_{H^2(D)} .
\]
The product rule for first derivatives gives
$\|\zeta\|_{H^1}\lesssim\|h\|_{H^1}$. This completes the proof of \eqref{engnl:mean}.
\end{proof}

We now turn to the coordinate energy $E_1$. Let $d=\operatorname{div}\eta$ and $\alpha=a-1$. Since $g=2+2d+O(|D_{\PlanePoint}\eta|^2)$ and $a^{-1}=1-\alpha+O(\alpha^2)$, linearizing \eqref{engnl:gauge} at $\eta=0$, $a=1$, we obtain the system
\[
 \eta_\tau-\nu\Delta\eta=2\nu[\mathcal Td+(d(0)+\alpha)\PlanePoint]+f,
 \qquad \alpha_\tau+4\nu(d(0)+\alpha)=q .
\]
For this system with zero initial data, the a priori estimate of Proposition~\ref{rw22:inverse} on the disk reads
\begin{equation}\label{engnl:inverse}
 E_1\lesssim\nu^{-3/2}\|A_s(f_\tau)\|_{L^2}
 +\nu^{-1/2}\|B_s(f)\|_{L^2}+\nu^{-1}\|I_s(f)\|_{L^\infty}
 +\nu^{-1/2}\|q\|_{L^2}.
\end{equation}

\begin{lemma}[Nonlinear displacement estimate]\label{rw04:displacement}
If $E_1\le k_0$ and the coordinates solve \eqref{engnl:gauge} with the identity as initial map, then
\begin{equation}\label{engnl:coordinate}
 E_1\le C E_2/\nu+C(E_1+E_2/\nu)E_1.
\end{equation}
\end{lemma}
\begin{proof}
\emph{Step 1. The residuals.}
Let $H=D_{\PlanePoint}\eta$, $K=D_{\PlanePoint}\eta_\tau$ and $d=\operatorname{tr}H$. Since
$A=(I-H)^{-1}$, we have $A-I=HA=H+H^2A$, which gives
\begin{align*}
 g&=\operatorname{tr}\big((I+HA)(I+HA)^{\mathsf T}\big)=2+2\operatorname{tr}(HA)+|HA|_{\mathrm F}^2=2+2d+e,\\
 e&=2\operatorname{tr}(H^2A)+|HA|_{\mathrm F}^2.
\end{align*}
By $a^{-1}=1-\alpha+\alpha^2/a$ and the definition of $\gamma$, with
$\gamma_L=2\nu[\mathcal Td+(d(0)+\alpha)\PlanePoint]$, we get
\begin{align*}
 a\gamma&=\gamma_L+\nu[\mathcal Te+e(0)\PlanePoint]-(2\nu\alpha^2/a)\PlanePoint,\\
 \alpha_\tau+4\nu(d(0)+\alpha)
 &=4\nu(a^{-1}-1+\alpha)-2\nu e(0).
\end{align*}
Substituting the first line into the third equation of \eqref{engnl:gauge}, we obtain the linearized system above with
\begin{align*}
 f&=-v-(C/a-I)v+R,\qquad q=4\nu\alpha^2/a-2\nu e(0),\\
 R&=\nu(G/a-I):D_{\PlanePoint}^2\eta+(B/a-I)\gamma_L
     +\frac{\nu B}{a}[\mathcal Te+e(0)\PlanePoint]-\frac{2\nu\alpha^2}{a^2}B\PlanePoint .
\end{align*}
At $\tau=0$, we have $G=B=C=I$, $a=1$ and $\eta=0$, so that
\[
 f(0)=-v(0),\qquad f(0)|_{\partial D}=0,\qquad q(0)=0,
\]
which is the initial compatibility required in \eqref{engnl:inverse}.

The time derivative of the source also involves the trace $K(0)$ at the center.
For almost every $\tau$, $K\in H^1((0,1);L^2_\theta)$ and
$r^{-1}\Omega K\in L^2(dr\,d\theta)$. By the angular Poincar\'e inequality,
the radial trace of $K$ at zero is independent of $\theta$.
Since $\eta_\tau|_{\partial D}=0$, the divergence theorem gives $\int_D K\,d\PlanePoint=0$. By $K(r,\theta)=K(0)+\int_0^r\partial_y K(y,\theta)\,dy$ and $|D|=\pi$, we have
\begin{align*}
 \pi K(0)
 &=-\int_{\mathbb T}\!\int_0^1 r\int_0^r\partial_y K(y,\theta)\,dy\,dr\,d\theta
 =-\tfrac12\int_{\mathbb T}\!\int_0^1(1-y^2)\partial_y K(y,\theta)\,dy\,d\theta,\\
 |K(0)|&\lesssim \left(\int_0^1 y^{2s-1}\,dy\right)^{1/2}
                        \|wD_{\PlanePoint}^2\eta_\tau\|_2 .
\end{align*}
Let $\mathcal V(f)$ denote the sum of the first three terms on the right-hand side of \eqref{engnl:inverse}. By the definition of $E_2$ and $\|v\|_2\lesssim\|D_{\PlanePoint}^2v\|_2$, we have
\[
 \mathcal V(v)\lesssim\nu^{-3/2}\sqrt\nu E_2
                  +\nu^{-1/2}\nu^{-1/2}E_2+\nu^{-1}E_2
 \lesssim\nu^{-1}E_2 .
\]

\emph{Step 2. Quadratic coordinate terms.}
We write $|u|_w=A_s(u)$. By the definition of $E_1$, Lemma~\ref{rw04:coeff} (applied also to the lower derivatives) and the scalar equation for $\alpha$, we have
\begin{align*}
 \|\mathcal C(H)+\mathcal C(D_{\PlanePoint}H)+|\alpha|\|_{L^\infty_\tau}
       +\||D_{\PlanePoint}^2 H|_w\|_{L^\infty_\tau} &\lesssim E_1,\\
 \sum_{j=0}^3\||D_{\PlanePoint}^jH|_w\|_{L^2_\tau}
      +\|\alpha\|_{L^2_\tau} &\lesssim\nu^{-1/2}E_1,\\
 \||H_\tau|_w+|D_{\PlanePoint}H_\tau|_w\|_{L^2_\tau}
      +\|\alpha_\tau\|_{L^2_\tau} &\lesssim\sqrt\nu E_1 .
\end{align*}
For the last scalar bound, we use
$|\alpha_\tau|\lesssim\nu(|\alpha|+|H(0)|)$ and
$|H(0)|\lesssim\|\eta\|_{H^3}$; here and below, $H(0)$ in a spatial estimate denotes the value of $H$ at $\PlanePoint=0$.
For clarity, the weighted lower derivatives in these time integrals obey
\[
 \sum_{j=0}^{m-1}A_s(D_{\PlanePoint}^j b)
 \lesssim \|b\|_{H^m(D)}
 \lesssim \|b\|_2+\|D_{\PlanePoint}^m b\|_2,\qquad m\ge1 .
\]
Indeed, $\|w z\|_2\lesssim\|z\|_{H^1(D)}$ and $w|\Omega z|\le |D_{\PlanePoint}z|$.
Take $(b,m)=(\eta,4),(\eta_\tau,2)$ and use
$\|\eta_\tau\|_2\lesssim\|D_{\PlanePoint}^2\eta_\tau\|_2$.
In particular $D_{\PlanePoint}\eta$ has a time derivative in $L^2_\tau H^1_w$,
where $H^1_w$ denotes the space with $b,D_{\PlanePoint}b\in L_w^2$.
The estimate of Step~1, with the disk mean added for a general function, gives a continuous center trace on this space. Hence
$\partial_\tau H(\tau,0)=K(\tau,0)$ in distributions in $\tau$.
For $0\le j\le2$, as in the proof of Lemma~\ref{rw04:coeff}, we have
\[
 |D_{\PlanePoint}^j\mathcal T e|_w
 \le \int_0^1 q^{j+s-1}\,dq\,|D_{\PlanePoint}^{j+1}e|_w
 = (j+s)^{-1}|D_{\PlanePoint}^{j+1}e|_w .
\]
As a function of the matrix $H$, $e$ vanishes to second order at $H=0$. By the product rule, we get
\begin{align*}
 |D_{\PlanePoint}^3e|_w\lesssim{}&
 \mathcal C(H)|D_{\PlanePoint}^3H|_w
 +\mathcal C(D_{\PlanePoint}H)|D_{\PlanePoint}^2H|_w
 +\mathcal C(D_{\PlanePoint}H)^2|D_{\PlanePoint}H|_w,\\
 |D_{\PlanePoint}e_\tau|_w\lesssim{}&
 \mathcal C(H)|D_{\PlanePoint}H_\tau|_w+\mathcal C(D_{\PlanePoint}H)|H_\tau|_w .
\end{align*}
At the center, we have $|e_\tau(\tau,0)|\lesssim |H(\tau,0)|\,|H_\tau(\tau,0)|$, and $H_\tau(\tau,0)=K(0)$ is bounded by the estimate of Step~1.
For $(G/a-I):D_{\PlanePoint}^2\eta$, the two spatial derivatives give the products
$(G/a-I)D_{\PlanePoint}^3H$, $D_{\PlanePoint}(G/a)D_{\PlanePoint}^2H$ and $D_{\PlanePoint}^2(G/a)D_{\PlanePoint}H$,
and the time derivative gives $(G/a-I)D_{\PlanePoint}H_\tau+\partial_\tau(G/a)D_{\PlanePoint}H$.
These products satisfy the same bounds, with $|\alpha|$ and $|\alpha_\tau|$ added to the norms of $H$ and $H_\tau$.
For the terms in which both spatial derivatives act on the prefactor of a nonlocal field, use
\[
 \mathcal C(\mathcal T d)\le\mathcal C(D_{\PlanePoint}d),\qquad
 \mathcal C(\mathcal T e)\lesssim\mathcal C(H)\mathcal C(D_{\PlanePoint}H).
\]
More explicitly, put $M=B/a-I$ and $Z=\mathcal T d+(d(0)+\alpha)\PlanePoint$. Then
\begin{align*}
 \||D_{\PlanePoint}^2(MZ)|_w\|_{L^2_\tau}
 &\lesssim\|\mathcal C(M)\|_\infty\||D_{\PlanePoint}^2Z|_w\|_2
   +\|\mathcal C(D_{\PlanePoint}M)\|_\infty\||D_{\PlanePoint}Z|_w\|_2\\
 &\quad+\||D_{\PlanePoint}^2M|_w\|_2\|\mathcal C(Z)\|_\infty
 \lesssim\nu^{-1/2} E_1^2,\\
 \||\partial_\tau(MZ)|_w\|_{L^2_\tau}
 &\lesssim\|\mathcal C(M)\|_\infty\||Z_\tau|_w\|_2
 +\||M_\tau|_w\|_2\|\mathcal C(Z)\|_\infty
 \lesssim\sqrt\nu E_1^2 .
\end{align*}
Here the outer norms are time norms. For $M=B/a$ and
$Z=\mathcal Te+(e(0)-2\alpha^2/a)\PlanePoint$, the same bounds hold because $Z$ is quadratic and $\mathcal C(M)$ is bounded.
For the supremum term, denote the two fields $Z$ above by $Z_1,Z_2$,
respectively. At each time the dilation estimate with $j=1$ gives
\begin{align*}
 \mathcal C(Z_1)+|D_{\PlanePoint} Z_1|_w
 &\lesssim \mathcal C(D_{\PlanePoint}H)+|D_{\PlanePoint}^2H|_w
            +|H(0)|+|\alpha|\lesssim E_1,\\
 \mathcal C(Z_2)+|D_{\PlanePoint} Z_2|_w
 &\lesssim \mathcal C(H)\mathcal C(D_{\PlanePoint}H)
       +|D_{\PlanePoint}^2e|_w+|H(0)|^2+|\alpha|^2\lesssim E_1^2 .
\end{align*}
Use $I_s(MZ)\lesssim \mathcal C(M)|D_{\PlanePoint}Z|_w+
(\mathcal C(M)+\mathcal C(D_{\PlanePoint}M))\mathcal C(Z)$ also
with $M=G/a-I$ and $Z=D_{\PlanePoint}^2\eta$.
Therefore, we obtain
\begin{align*}
 \|I_s(R)\|_{L^\infty_\tau}&\lesssim\nu E_1^2,&
 \|B_s(R)\|_{L^2_\tau}&\lesssim\sqrt\nu E_1^2,\\
 \||R_\tau|_w\|_{L^2_\tau}&\lesssim\nu^{3/2}E_1^2,&
 \|q\|_{L^2_\tau}&\lesssim\sqrt\nu E_1^2 .
\end{align*}

\emph{Step 3. The mixed source.}
Let $K_1=C/a-I$. By the chain rule and the bounds of Step~2, we have
\[
 \|\mathcal C(K_1)+\mathcal C(D_{\PlanePoint}K_1)\|_{L^\infty_\tau}\lesssim E_1,\quad
 \||D_{\PlanePoint}^2K_1|_w\|_{L^2_\tau}\lesssim\nu^{-1/2}E_1,\quad
 \||\partial_\tau K_1|_w\|_{L^2_\tau}\lesssim\sqrt\nu E_1 .
\]
When a derivative falls on the coefficient, we use $\mathcal C(v)\lesssim I_s(v)$, which gives
\begin{align*}
 \||\partial_\tau(K_1v)|_w\|_{L^2_\tau}
 &\lesssim \sqrt\nu E_1\|I_s(v)\|_{L^\infty_\tau}
          +E_1\||v_\tau|_w\|_{L^2_\tau}
   \lesssim\sqrt\nu E_1 E_2,\\
 \|B_s(K_1v)\|_{L^2_\tau}
 &\lesssim E_1\|B_s(v)\|_{L^2_\tau}
        +\||D_{\PlanePoint}^2K_1|_w\|_{L^2_\tau}\|\mathcal C(v)\|_{L^\infty_\tau}
   \lesssim\nu^{-1/2}E_1 E_2 .
\end{align*}
Similarly, we have $\|I_s(K_1v)\|_{L^\infty_\tau}\lesssim E_1E_2$. Therefore,
\[
 \mathcal V(K_1v)\lesssim\nu^{-1}E_1E_2,\qquad
 \mathcal V(R)+\nu^{-1/2}\|q\|_{L^2_\tau}\lesssim E_1^2 .
\]
These bounds imply $A_s(f_\tau)\in L^2_\tau$. Differentiating the
linearized equation in distributions and using the center estimate of Step~1
and \eqref{egc:scale}, we get
\[
 A_s(\eta_{\tau\tau})
 \lesssim A_s(f_\tau)+\nu\big(A_s(D_{\PlanePoint}^2\eta_\tau)+|\alpha_\tau|\big)
 \in L^2_\tau .
\]
The interpolation argument of Lemma~\ref{rw22:trace} yields the
continuous traces. Hence Lemma~\ref{rw22:density} applies even when
$f(0)=-v(0)$ is nonzero in the disk.
Since $f=-v-K_1v+R$, by \eqref{engnl:inverse}, we conclude that
\[
 E_1\lesssim\mathcal V(v)+\mathcal V(K_1v)+\mathcal V(R)+\nu^{-1/2}\|q\|_{L^2_\tau}
 \lesssim\frac{E_2}{\nu}+\frac{E_1E_2}{\nu}+E_1^2 .
\]
This completes the proof of \eqref{engnl:coordinate}.
\end{proof}

\subsection{Bootstrap and continuation}

\begin{lemma}[Uniform bootstrap at size $\nu$]\label{rw04:bootstrap}
Assume that the coordinates satisfy the assumptions of Proposition~\ref{eng:linear}. There exist $k,c>0$, independent of $\nu$ and of the interval, such that $\|h_0\|_{H^2}\le c\nu$ and $E_1+(E_2^*+E_3)/\nu\le k$ imply
\begin{equation}\label{engnl:bootstrap}
 E_3\le C\delta_n,\qquad E_2^*+\nu E_1\le C(\delta_a+\delta_n^2/\nu).
\end{equation}
In particular, if $c$ is sufficiently small, the assumed bound improves to $E_1+(E_2^*+E_3)/\nu\le k/2$.
\end{lemma}
\begin{proof}
Let $B=E_1+(E_2^*+E_3)/\nu$ and take $k<\min(k_0,e_*)$.
The Piola identity gives $\operatorname{div}V=0$ and $V$ has zero
wall trace. The coefficients of $S_c,S_m$ are independent of $z$, and
$Q$ is projected, so $P_0(S_c+S_m+Q)=0$. Lemma~\ref{rw04:products}
gives the required weighted force norm. Since $V(0)=P_{\ne}h_0$, by
Proposition~\ref{eng:linear} and the passage to energy coordinates in
Lemma~\ref{rw22:density}, we have
\begin{align*}
 E_3
 &\le C\delta_n+C\nu^{-1/2}\|e^{2b\tau}(S_c+S_m+Q)\|_{L^2\ForcingSpace}\\
 &\le C\delta_n+C\big(E_1+E_2^*/\nu+E_3/\nu\big)E_3
 \le C\delta_n+CkE_3 .
\end{align*}
Taking $k$ small enough so that $Ck\le1/2$, we get $E_3\le 2C\delta_n$.

Since $E_2/\nu\le B\le k$, we have $E_2^2/\nu\le kE_2^*$. By \eqref{engnl:mean}, we get
\[
 (1-Ck)E_2^*+\Pi\le C\delta_a+C E_3^2/\nu
                   \le C\delta_a+4C^3\delta_n^2/\nu .
\]
Multiplying \eqref{engnl:coordinate} by $\nu$ and using $E_1+E_2/\nu\le k$, we get
\[
 (1-Ck)\nu E_1\le C E_2\le C E_2^* .
\]
Taking $k$ small enough so that $Ck\le1/2$ in the three estimates, we obtain \eqref{engnl:bootstrap}.
Dividing by $\nu$, we also have
\[
 B\le C_*\left(\delta_a/\nu+\delta_n/\nu+(\delta_n/\nu)^2\right)
       \le C_{\ell_0}(c+c^2)\le k/2 .
\]
Here $\delta_n\le\delta$ and
$L_z^{1/2}\|P_0h_0\|_{H^2(D)}\le\delta$ by orthogonality on the pipe.
We choose $c$ after $k$. All constants are independent of the length of the interval.
\end{proof}

Two special cases illustrate \eqref{engnl:bootstrap}. If $\delta_n=0$, then $V=0$ throughout the interval. If $\delta_a=0$, the averaged equations start from zero, and the first contribution to their bound is $C\delta_n^2/\nu$, which comes from the Reynolds stress $P_0(V_h\otimes V)$ of Lemma~\ref{rw04:reynolds}.

\begin{lemma}[Continuation in physical time]\label{rw04:continue}
Suppose that a smooth physical solution starting with identity coordinates satisfies
\[
 \sup_{T<T_{\max}}\big[E_1(T)+\nu^{-1}(E_2^*(T)+E_3(T))\big]\le k
\]
on its maximal common interval of existence in coordinate time, with $k$ sufficiently small. Then the physical solution and its coordinates extend across any finite endpoint. Its nonzero modes decay exponentially in the physical $L^2$ norm, and, for fixed $\nu$, its physical mean perturbation tends to zero in $L^2(D)$.
\end{lemma}
\begin{proof}
\emph{Step 1. The velocity.}
By \eqref{engnl:trace} and $H^{1,1}\hookrightarrow L^\infty$, we have $\|V\|_\infty\lesssim F_1$. By the definition of $U$ and the embedding $H^2(D)\hookrightarrow L^\infty(D)$, we get
\[
 \|u(t)\|_\infty
 \lesssim 1+F_1(\tau(t))+\|v(\tau(t))\|_{H^2(D)}
                               +\|\zeta(\tau(t))\|_{H^2(D)} .
\]
Let $t_{\max}=\lim_{\tau\uparrow T_{\max}}t(\tau)$.
Since $dt=a^{-1}d\tau$ with $1/2\le a\le2$, for each physical time
$T<t_{\max}$ we obtain
\begin{align*}
 \int_0^T\|u(t)\|_\infty^2\,dt
 &\lesssim T+\int_0^{\tau(T)}(F_1^2+\|v\|_{H^2}^2+\|\zeta\|_{H^2}^2)\,d\tau\\
 &\lesssim T+\nu^{-1}\big(E_3(\tau(T))^2+E_2^*(\tau(T))^2\big)
 \le T+\nu k^2 .
\end{align*}
Let $A_D$ be the no-slip Stokes operator on the pipe. Taking the $L^2$ inner product of the velocity equation with $A_Du$ and using Young's inequality, we get
\begin{align*}
 \tfrac12\tfrac d{dt}\|\nabla u\|_2^2+\nu\|A_Du\|_2^2
 &\le (\|u\|_\infty\|\nabla u\|_2+4\nu |\mathcal O|^{1/2})\|A_Du\|_2\\
 &\le \tfrac\nu2\|A_Du\|_2^2+
       C\nu^{-1}\|u\|_\infty^2\|\nabla u\|_2^2+C\nu|\mathcal O| .
\end{align*}
By Gronwall's inequality, we obtain
\[
 \sup_{0\le t<T}\|\nabla u(t)\|_2^2
 \le\big(\|\nabla u(0)\|_2^2+C\nu T|\mathcal O|\big)
       \exp\!\left(C\nu^{-1}\int_0^T\|u\|_\infty^2\,dt\right)<\infty .
\]
If $t_{\max}<\infty$, this bound is uniform as $T\uparrow t_{\max}$.
Lemma~\ref{engaux:local} therefore extends the physical solution across $t_{\max}$.

\emph{Step 2. The coordinates.}
By \eqref{engnl:gauge}, $a_t=aa_\tau$ and $|g(0)-2|\lesssim |D_{\PlanePoint}\eta(0)|$, we have
\begin{align*}
 a_t&=4\nu-2\nu a g(0)=-4\nu(a-1)-2\nu a(g(0)-2),\\
 \nu^{-1}\|a_t\|_{L^\infty_t}+\nu^{-1/2}\|a_t\|_{L^2_t}
 &\lesssim
  \|a-1\|_{L^\infty_\tau}+\sqrt\nu\|a-1\|_{L^2_\tau}
  +\|\eta\|_{L^\infty_\tau H^3}+\sqrt\nu\|\eta\|_{L^2_\tau H^3}
 \lesssim E_1 ,
\end{align*}
where we used $H^3(D)\hookrightarrow C^1(\overline D)$ and $dt=d\tau/a$.
As $\partial_t\eta=a\eta_\tau$ and $a$ has no spatial dependence,
the physical-time norm of Appendix~\ref{egc:main} satisfies
\[
 \|(\eta,a-1)\|_{\mathcal E([0,t(T)])}\le C_{\rm r}E_1(T).
\]
If $T_{\max}<\infty$, Step~1 extends the velocity across
$t_{\max}=\lim_{T\uparrow T_{\max}}t(T)\le2T_{\max}$.
By Lemma~\ref{rw23:smooth}, $m=P_0u_h$ has the regularity required
in Lemma~\ref{rw22:trace} near $t_{\max}>0$. The integral bounds
extend to the endpoint by monotone convergence. The time traces and
wall compatibility then follow from that lemma. Taking $C_{\rm r}k$
below the radius in Proposition~\ref{rw22:restart} gives the extension
of $\CoordinateMap,a$.

\emph{Step 3. Decay for fixed $\nu$.} The identities
\[
 (P_{\ne}u)^\sharp=(CV_h,JV_3),\qquad
 aW(\PlanePoint)-W(\PlanePoint-\eta)=(a-1)W(\PlanePoint)-2\PlanePoint\cdot\eta+|\eta|^2
\]
give the physical estimates, since $J^{\pm1}$ is bounded and
$\tau\ge t/2$. It remains to prove the convergence of the mean for fixed $\nu$.
The bounds on $E_1,E_2^*$ and the zero wall traces give
\[
 (v,\eta,J\zeta)\in L^2_\tau L^2(D),\qquad
 \|v_\tau\|_{L^2_\tau L^2}+\|\eta_\tau\|_{L^2_\tau L^2}
 \lesssim\sqrt\nu(E_2+E_1).
\]
The scalar equation in the proof of \eqref{engnl:mean} gives
$(J\zeta)_\tau=\nu\Delta(J\zeta)+H\in L^2_\tau L^2$.
Also $a-1\in H^1_\tau$ since
$|a_\tau|\lesssim\nu(|a-1|+\|\eta\|_{H^3})$.
Let $y$ be any one of these quantities. Since $y\in L^2_\tau$, there exist
$\tau_j\to\infty$ with $\|y(\tau_j)\|\to0$, and we have
\[
 \|y(\tau)\|^2
 =-2\lim_{j\to\infty}\int_\tau^{\tau_j}\langle y,y_\sigma\rangle\,d\sigma
 \le 2\|y\|_{L^2(\tau,\infty)}\|y_\sigma\|_{L^2(\tau,\infty)}\longrightarrow0.
\]
Thus, $y(\tau)\to0$ as $\tau\to\infty$, and the physical mean converges by the two identities above.
\end{proof}

\begin{lemma}[Passage to no-slip $H^2$ data]\label{rw04:approx}
After decreasing $c=c(\ell_0)$, global strong existence,
\eqref{eng:physfl}--\eqref{eng:physall} and convergence to $U_P$ at
fixed $\nu$ pass from smooth compatible data to every divergence-free
$h_0\in H^2$ with zero trace in the same smallness range.
\end{lemma}
\begin{proof}
Let $u$ be the local strong solution with initial datum $U_P+h_0$, and let $t_j\downarrow0$ in its interval of existence. By Lemmas~\ref{rw23:domaintrace} and~\ref{rw23:smooth}, the perturbations $h_j=u(t_j)-U_P$ are smooth and compatible at the wall, and
\[
 \|h_j-h_0\|_{H^2}\to0,\qquad
 (\|P_0h_j\|_{H^2},\|P_{\ne}h_j\|_{H^2})\to(\delta_a,\delta_n).
\]
Let $c_{\rm sm}$ be the smallness constant for smooth data, and let $c=c_{\rm sm}/2$. For all large $j$, we have
\[
 \|h_j\|_{H^2}\le\|h_0\|_{H^2}+\|h_j-h_0\|_{H^2}
             \le c_{\rm sm}\nu .
\]
We restart the coordinates at the identity at time $t_j$. Apply the smooth-data conclusion of Steps~1--4 in Section~\ref{eng:proof-main}, which is established before invoking this approximation. For each such $j$ the restarted solution is global. By uniqueness it coincides with $u$ on their common interval, so joining the restarted solution to $u|_{[0,t_j]}$ already gives a global strong solution.

Fix $t>0$ and take $j$ large enough so that $t_j<t$. Applying the fluctuation estimate from the time $t_j$ and letting $j\to\infty$, we get
\[
 \|P_{\ne}u(t)\|_2
 \le C\lim_{j\to\infty} e^{-b_0\sqrt\nu(t-t_j)}\|P_{\ne}h_j\|_{H^2}
 =C e^{-b_0\sqrt\nu t}\delta_n .
\]
Similarly, with $\delta_{a,j}=\|P_0 h_j\|_{H^2}$ and
$\delta_{n,j}=\|P_{\ne}h_j\|_{H^2}$, the mean estimate for smooth solutions gives
\[
 \|P_0u(t)-U_P\|_2
 \le C\lim_{j\to\infty}\left(\frac{\delta_{a,j}}{\nu}
                          +\frac{\delta_{n,j}^2}{\nu^2}\right)
 =C\left(\frac{\delta_a}{\nu}+\frac{\delta_n^2}{\nu^2}\right).
\]
For fixed $\nu$, applying Lemma~\ref{rw04:continue} from one such time $t_j$ gives the convergence as $t\to\infty$.
\end{proof}

\section[Stability on the fixed pipe]{Proof of the fixed-period threshold}\label{eng:proof-main}
In this section, we prove Theorem~\ref{eng:main}. The three energy estimates of Section~\ref{engnl:section} hold on the common interval of existence, and, by Part~II, the decay rate in the linear input is uniform over all nonzero axial frequencies. We first compare the modulated and the fixed profiles, and then use the resulting estimates to continue the physical solution together with its coordinates.

\begin{lemma}[Control in physical coordinates]\label{rw20:physical}
Let $E_1,E_2^*,E_3$ be the energies of Section~\ref{engnl:section} on an interval on which $E_1\le e_*$, with $e_*$ sufficiently small. Then, for every $t\ge0$ in the corresponding physical interval,
\begin{align*}
 \|P_{\ne}u(t)\|_2&\lesssim e^{-b\tau(t)}E_3,\\
 \|P_0u(t)-U_{\mathrm{mod}}(t)\|_2&\lesssim E_2^*,\\
 \|P_0u(t)-U_P\|_2&\lesssim E_2^*+E_1 .
\end{align*}
\end{lemma}
\begin{proof}
Fix a time and let $\kappa=\|D_{\PlanePoint}\eta\|_\infty\lesssim E_1<1/2$.

\emph{Step 1. $\CoordinateMap(D)=D$.}
Since the singular values of $D_{\PlanePoint}\CoordinateMap=I-D_{\PlanePoint}\eta$ lie in $[1-\kappa,1+\kappa]$ and $\det(I-\sigma D_{\PlanePoint}\eta)>0$ for $0\le\sigma\le1$, we have
\[
 (1-\kappa)^2\le J^{-1}=\det(I-D_{\PlanePoint}\eta)\le (1+\kappa)^2 .
\]
We extend $\eta$ by zero outside $D$. For $\PlanePoint\in D$ and $\PlanePoint'\notin D$, we take $\PlanePoint_b\in[\PlanePoint,\PlanePoint']\cap\partial D$. By $\eta(\PlanePoint')=\eta(\PlanePoint_b)=0$ and the convexity of $D$, we get
\[
 |\eta(\PlanePoint)-\eta(\PlanePoint')|=|\eta(\PlanePoint)-\eta(\PlanePoint_b)|
 \le\kappa|\PlanePoint-\PlanePoint_b|\le\kappa|\PlanePoint-\PlanePoint'|.
\]
For two points of $D$, the same bound follows from the convexity of $D$. Thus, the extension is $\kappa$-Lipschitz on $\mathbb R^2$, and
\[
 (1-\kappa)|\PlanePoint-\PlanePoint'|\le|\CoordinateMap(\PlanePoint)-\CoordinateMap(\PlanePoint')|\le(1+\kappa)|\PlanePoint-\PlanePoint'| .
\]
For each $\PhysicalPoint\in\mathbb R^2$, the equation $\CoordinateMap(\PlanePoint)=\PhysicalPoint$, that is, $\PlanePoint=\PhysicalPoint+\eta(\PlanePoint)$, has a unique solution by the contraction mapping principle. If $\PhysicalPoint\notin D$, this solution is $\PlanePoint=\PhysicalPoint$. If $\PhysicalPoint\in D$ and $\PlanePoint\notin D$, then $\PlanePoint=\PhysicalPoint+\eta(\PlanePoint)=\PhysicalPoint\in D$, which is a contradiction. Therefore, $\CoordinateMap(D)=D$.

\emph{Step 2. The pullback identities.}
Let $f^\sharp(t,\PlanePoint,z)=f(t,\CoordinateMap(t,\PlanePoint),z)$. Since $\CoordinateMap$ is independent of $z$, we have
\[
 (P_0f)^\sharp(t,\PlanePoint)
   =L_z^{-1}\int_0^{L_z} f(t,\CoordinateMap(t,\PlanePoint),z)\,dz
   =P_0(f^\sharp)(t,\PlanePoint),\qquad (P_{\ne}f)^\sharp=P_{\ne}(f^\sharp).
\]
By the definition of $U$, we get
\[
 \begin{aligned}
 (P_{\ne}u)^\sharp&=(CV_h,JV_3),\\
 (P_0u-U_{\mathrm{mod}})^\sharp&=(Cv,J\zeta),\\
 (P_0u-U_P)^\sharp&=(Cv,J\zeta+aW(\PlanePoint)-W(\CoordinateMap)).
 \end{aligned}
\]

\emph{Step 3. The estimates.}
By $d\PhysicalPoint=J^{-1}d\PlanePoint$, the axial Poincar\'e inequality and $\|\partial_zV\|_2\le\|w\partial_zV\|_2\le\|V\|_{\VelocitySpace}$, we have
\begin{align*}
 \|P_{\ne}u(t)\|_{L^2(\mathcal O)}^2
 &=\int_{D\times\mathbb T} \big(|CV_h|^2+|JV_3|^2\big)J^{-1}\,d\PlanePoint\,dz\\
 &\le C\|V\|_{L^2(\mathcal O)}^2
 \le C\ell_0^{-2}\|\partial_z V\|_2^2
 \le C_{\ell_0} e^{-2b\tau(t)}E_3^2 .
\end{align*}
For the modulated mean, by the second identity of Step~2, we have
\[
 L_z^{-1/2}\|P_0u(t)-U_{\mathrm{mod}}(t)\|_{L^2(\mathcal O)}
 \le C\big(\|v\|_{L^2(D)}+\|\zeta\|_{L^2(D)}\big)\le C E_2^* .
\]
For the fixed mean, since \(W(\CoordinateMap)=1-|\PlanePoint-\eta|^2=W(\PlanePoint)+2\PlanePoint\cdot\eta-|\eta|^2\), we have
\begin{align*}
 aW(\PlanePoint)-W(\CoordinateMap)&=(a-1)W(\PlanePoint)-2\PlanePoint\cdot\eta+|\eta|^2,\\
 \|aW-W\circ \CoordinateMap\|_{L^2(D)}
 &\le |a-1|\|W\|_2+(2+\|\eta\|_\infty)\|\eta\|_2
 \le C E_1,\\
 L_z^{-1/2}\|P_0u(t)-U_P\|_{L^2(\mathcal O)}
 &\le C\big(\|v\|_{L^2(D)}+\|\zeta\|_{L^2(D)}
                         +\|aW-W\circ \CoordinateMap\|_{L^2(D)}\big)
 \le C(E_2^*+E_1).
\end{align*}
This completes the proof of the lemma.
\end{proof}

\begin{proof}[Proof of Theorem~\ref{eng:main}]
We first consider smooth compatible data for which the physical solution is smooth up to the initial time. In particular
$m=P_0u_h\in C_tC^4_{\PhysicalPoint}\cap C_t^1C^2_{\PhysicalPoint}$
on a short closed interval. In the approximation below, all such data are obtained by starting a strong solution at a strictly positive time. By Lemma~\ref{engaux:local} and Proposition~\ref{rw22:restart}, the physical solution and its coordinates, starting from the identity, exist for a short time. Let $T_{\max}$ be the maximal common time of existence, measured in $\tau$. With the rate \(b=\epsilon\sqrt\nu\) of Proposition~\ref{eng:linear}, we define, for $0\le T<T_{\max}$,
\[
 B(T)=E_1(T)+\nu^{-1}\big(E_2^*(T)+E_3(T)\big).
\]

\emph{Step 1. The bootstrap bound.} Let $k_{\rm r}$ be the radius in Proposition~\ref{rw22:restart}, let
$C_{\rm r}$ be the constant in the bound for the augmented coordinate norm
in Lemma~\ref{rw04:continue}, and let $e_*$ and $k_{\rm b}$ be the constants of Proposition~\ref{eng:linear}
and Lemma~\ref{rw04:bootstrap}. We take
\[
 0<k\le\min\{e_*/2,k_{\rm r}/(2C_{\rm r}),k_{\rm b},1/4\}.
\]
Orthogonality on $\mathcal O$ gives
\[
 L_z\|P_0h_0\|_{H^2(D)}^2+\delta_n^2=\delta^2 .
\]
Take $c$ small enough for Lemma~\ref{rw04:bootstrap} and
$L_z^{-1/2}c\le k_{\rm r}$. This gives
$\|(P_0h_0)_h\|_{H^2(D)}\le k_{\rm r}\nu$ as required to start the coordinates.
If $B(T)\le k$, then $E_1\le e_*$ and $C_{\rm r}E_1\le k_{\rm r}$, and by
Lemma~\ref{rw04:bootstrap}, we have, for $\delta\le c\nu$,
\begin{align}
 B(T)
 &\le C\left(\frac{\delta_a+\delta_n}{\nu}
                           +\frac{\delta_n^2}{\nu^2}\right)
 \le C_{\ell_0}(c+c^2)\le k/2 .
 \label{der:radius}
\end{align}
By \eqref{engnl:init}, $B(0)\lesssim(\delta_a+\delta_n)/\nu
\lesssim_{\ell_0}c$. Decrease $c$ so that $B(0)<k/2$.
We take the maximal common interval above within the small coordinate
ball $\|(\eta,a-1)\|_{\mathcal E([0,t(T)])}<k_{\rm r}$.
This strict inequality holds for short times by the initial traces,
$a_t(0)=0$ and the continuity in Lemma~\ref{rw22:trace}.

\emph{Step 2. Continuity of $B$.} Let $f(\tau)$ be a continuous spatial norm and let $m_f(T)=\max_{0\le\tau\le T}f(\tau)$. For $h>0$, we have
\[
 0\le m_f(T+h)-m_f(T)
 \le \sup_{T\le\tau\le T+h}|f(\tau)-f(T)|\longrightarrow0 .
\]
The same inequality on $[T-h,T]$ gives continuity from the left.
By Lemma~\ref{rw22:trace} and the integral terms of $E_1$, on compact intervals we have
\[
 \eta\in C_\tau H^3\cap L^2_\tau H^4,\qquad
 \eta_\tau\in C_\tau H^1\cap L^2_\tau H^2.
\]
Since $C^{-1},J^{-1}$ depend smoothly on $D_{\PlanePoint}\eta$, the
identities $U_h=C^{-1}u_h^\sharp$ and $U_3=J^{-1}(u_3^\sharp-aW)$
give $U\in C_\tau H^2\cap L^2_\tau H^3$ and $U_\tau\in L^2_\tau H^1$.
Indeed, for $K=C^{-1},J^{-1}$, the chain rule gives
\begin{align*}
 \|K\|_{H^3(D)}&\lesssim 1+\|\eta\|_{H^4(D)},&
 \|K_\tau\|_{H^1(D)}&\lesssim \|\eta_\tau\|_{H^2(D)},\\
 \partial_\tau u^\sharp
 &=a^{-1}(u_t)^\sharp-(D_{\PhysicalPoint}u)^\sharp\eta_\tau .
\end{align*}
The constants in the first line are bounded for $\eta$ in a small $H^3(D)$ ball.
Here we used smoothness of the physical solution and the multiplication
bounds $H^2\cdot H^j\subset H^j$ for $j=1,2$. By the slice estimate
of Lemma~\ref{rw04:init},
\begin{align*}
 \|V\|_{\VelocitySpace}+I_s(v)+\|\zeta\|_{H^1}&\lesssim\|U\|_{H^2},\\
 \|\nabla V\|_{\VelocitySpace}+B_s(v)+A_s(v_\tau)
 &\lesssim\|U\|_{H^3}+\|U_\tau\|_{H^1}.
\end{align*}
Thus the velocity traces are continuous in the supremum norms
and the remaining integrands are locally square integrable.
For a time-integral term $I_g(T)=\|g\|_{L^2(0,T)}$, where $g(\tau)$ is a spatial norm, by the absolute continuity of the integral, we have
\[
 |I_g(T+h)^2-I_g(T)^2|
 =\int_{\min(T,T+h)}^{\max(T,T+h)} |g(\tau)|^2\,d\tau\longrightarrow0 .
\]
Thus, $B$ is continuous in $T$.

\emph{Step 3. Global existence.} Suppose that $B$ reaches the value $k$ before $T_{\max}$, and let $T_*$ be the first such time. Since $B(T_*)\le k$, \eqref{der:radius} gives
\[
 k=B(T_*)\le k/2 ,
\]
which is a contradiction. Therefore, $B(T)<k$ for all $T<T_{\max}$, and by \eqref{der:radius}, we have $\sup_{T<T_{\max}}B(T)\le k/2$. If $T_{\max}<\infty$, then
\[
 t_{\max}=\int_0^{T_{\max}}a^{-1}\,d\tau\le2T_{\max}<\infty,\qquad
 C_{\rm r}\sup_{T<T_{\max}}E_1(T)\le k_{\rm r}/2 .
\]
Steps~1 and~2 of Lemma~\ref{rw04:continue} extend the physical solution
and the coordinates across that endpoint. Since the augmented norm at
$t_{\max}$ is at most $k_{\rm r}/2$, it remains below $k_{\rm r}$ on a
short extension by continuity. This contradicts the maximality of $T_{\max}$.
Therefore, $T_{\max}=\infty$. Since $|a-1|\le E_1\le k$, we have $1/2\le a\le2$, and
\[
 t(T)=\int_0^T a^{-1}\,d\tau\ge T/2\longrightarrow\infty .
\]

\emph{Step 4. The decay estimates.} By Lemma~\ref{rw20:physical} and \eqref{engnl:bootstrap}, we have
\begin{align*}
 \tau(t)&=\int_0^t a(\tau(s))\,ds\ge t/2,\\
 \|P_{\ne}u(t)\|_2
 &\le C e^{-b\tau(t)} E_3
 \le C e^{-(\epsilon/2)\sqrt\nu\,t}\delta_n,\\
 \|P_0u(t)-U_{\mathrm{mod}}(t)\|_{L^2(\mathcal O)}
 &\le CE_2^*\le C(\delta_a+\delta_n^2/\nu),\\
 \|P_0u(t)-U_P\|_{L^2(\mathcal O)}
 &\le C(E_2^*+E_1)
 \le C\nu^{-1}(E_2^*+\nu E_1)
 \le C\big(\delta_a/\nu+\delta_n^2/\nu^2\big),
\end{align*}
where we used $\nu\le1$ in the last line. Since $U_P$ is independent of $z$, the two axial projections are orthogonal, and
\[
 \|u-U_P\|_2^2=\|P_{\ne}u\|_2^2+\|P_0u-U_P\|_{L^2(\mathcal O)}^2 .
\]
This proves \eqref{eng:physfl} and \eqref{eng:physall}. For each fixed $\nu$, the mean converges by Lemma~\ref{rw04:continue}, and the fluctuation converges to zero by \eqref{eng:physfl}. By Lemma~\ref{rw04:approx}, both conclusions hold for general no-slip initial data in $H^2$.

\emph{Step 5. The upper bound at the endpoint.} If
$\delta=o(\nu)$, then $\delta\le c\nu$ for all sufficiently small
$\nu$ and
\[
 \sup_{t\ge0}\|u^\nu(t)-U_P\|_2
 \le C\big(\delta+\delta/\nu+(\delta/\nu)^2\big)\longrightarrow0 .
\]
This proves uniform stability at $\beta=1$ for both classes of
Definition~\ref{eng:criterion}.
\end{proof}

\section[Short axial periods]{Short axial periods in the physical pipe}
\label{enghi:section}

In this section, we prove Theorem~\ref{eng:short}. We keep the physical pipe $\Omega=D\times(\mathbb R/L_z\mathbb Z)$,
$L_z=2\pi/\ell_0$, fixed and consider velocities that are periodic with the
shorter period $2\pi/k_0$, where $k_0$ is an integer multiple of $\ell_0$.
Their nonzero axial Fourier frequencies $l$ satisfy $|l|\ge k_0$, so that the
axial diffusion $-\nu\partial_z^2$ damps each of these modes at
a rate at least $\nu k_0^2$. The axial mean evolves on the disk and
requires its own estimate.

In this section, $u$ denotes the perturbation, so that the total velocity is
$Ue_3+u$ with $U(\PhysicalPoint)=1-|\PhysicalPoint|^2$. We prescribe the pressure drop and take
all norms on the pipe with respect to Lebesgue measure on $\Omega$. For the axial averages, by Jensen's inequality, we have
\[
 P_0 f(\PhysicalPoint)=\frac{1}{L_z}\int_0^{L_z}f(\PhysicalPoint,z)\,dz,\qquad
 \|P_0 f\|_{L^2(D)}\le L_z^{-1/2}\|f\|_{L^2(\Omega)} .
\]
Let $\mathbb P$ be the orthogonal projection onto solenoidal fields with
zero normal trace, and let $A=-\mathbb P\Delta$ be the no-slip Stokes operator, which commutes
with axial translations. By Lemma~\ref{engaux:stokes}, we have
\begin{equation}\label{enghi:stokes}
 \|A^{1/2}w\|_2=\|\nabla w\|_2,\qquad
 \|w\|_{H^2}+\|\nabla\pi_S\|_2\le C\|Aw\|_2,\qquad
 Aw=-\Delta w+\nabla\pi_S .
\end{equation}

Fix $0<\nu\le1$ and $k_0\in\ell_0\mathbb N$ with $\mu=\nu k_0^2\ge2$.
For $w\in D(A)$, we set
\[
 N_0=\|w\|_2,\qquad N_1=\|\nabla w\|_2,\qquad N_2=\|Aw\|_2 .
\]
If $w$ is supported in $|l|\ge k_0$, write $w=L_z^{-1/2}\sum_l w_l(\PhysicalPoint)e^{ilz}$. By Parseval's identity and \eqref{enghi:stokes}, we have
\[
 k_0^2 N_0^2\le \sum_l l^2\|w_l\|_{L^2(D)}^2
    =\|\partial_z w\|_2^2\le N_1^2=(Aw,w)\le N_0N_2 .
\]
Thus, $k_0N_0\le N_1$ and $N_1^2\le N_0N_2\le k_0^{-1}N_1N_2$, which gives
\[
 k_0N_1\le N_2,\qquad k_0^2N_0\le N_2 .
\]
We write $\|f\|_{L^p_\gamma B}=\|e^{\gamma t}f\|_{L^p(0,T;B)}$,
where $\gamma=c_1\mu$ and $0<c_1\le 1/16$ is fixed.
The constants below are independent of $k_0$, $\nu$ and $T$.

\begin{lemma}[Axial transport in the Stokes energy]\label{rw03:transport}
Let $B=B(t,\PhysicalPoint)$ be real with bounded horizontal gradient. Then for every
solenoidal $w\in D(A)$, we have
\begin{equation}
 |\Re\langle B\partial_z w,Aw\rangle|
       \le C\|\nabla B\|_\infty N_0N_2 .                       \label{enghi:comm}
\end{equation}
Moreover, $\|(I-\mathbb P)(B\partial_z w)\|_2\le\|\nabla_{\PhysicalPoint}B\|_\infty N_0$.
\end{lemma}
\begin{proof}
By \eqref{enghi:stokes}, we have $Aw=-\Delta w+\nabla\pi_S$. Integrating by parts in the Laplacian term and using $\partial_zw|_{\partial\Omega}=0$, we get
\begin{align*}
 \Re(B\partial_z w,-\Delta w)
 &=\Re\sum_j ((\partial_jB)\partial_z w,\partial_j w)
       +\tfrac12\int_\Omega B\,\partial_z|\nabla w|^2\\
 &= \Re\sum_j ((\partial_jB)\partial_z w,\partial_j w)
  \le \|\nabla_{\PhysicalPoint}B\|_\infty N_1^2 ,
\end{align*}
where $\int_\Omega B\,\partial_z|\nabla w|^2=0$ by axial periodicity. The same estimate for $-B$ bounds the absolute value of the real part.
Let $\psi\in H^1(\Omega)$. Integrating by parts, first with $\operatorname{div}w=0$ and $w|_{\partial\Omega}=0$ and then in $z$, we get
\[
 (B\partial_z w,\nabla\psi)
 =-(\partial_z w_h\cdot\nabla_{\PhysicalPoint} B,\psi)
 =(w_h\cdot\nabla_{\PhysicalPoint}B,\partial_z\psi).
\]
Since $I-\mathbb P$ is the orthogonal projection onto gradients, we have
\begin{align*}
 \|(I-\mathbb P)(B\partial_z w)\|_2
 &=\sup_{\|\nabla\psi\|_2=1}|(w_h\cdot\nabla_{\PhysicalPoint} B,\partial_z\psi)|
 \le \|\nabla_{\PhysicalPoint} B\|_\infty N_0 .
\end{align*}
In particular, the pressure part satisfies
\[
 |(B\partial_z w,\nabla\pi_S)|
 \le \|\nabla_{\PhysicalPoint} B\|_\infty N_0\|\nabla\pi_S\|_2
 \lesssim \|\nabla_{\PhysicalPoint} B\|_\infty N_0N_2 .
\]
Combining the two bounds and using $N_1^2\le N_0N_2$, we obtain \eqref{enghi:comm}.
\end{proof}

\begin{lemma}[Forced high-frequency velocity and pressure]\label{rw03:flat}
Let $w(0)\in D(A)$ and $F\in L^2_\gamma L^2$ be supported in $|l|\ge k_0$.
The solution of the linearized no-slip problem
\[
 w_t+U\partial_z w+(w_h\cdot\nabla_{\PhysicalPoint}U)e_3-\nu\Delta w+\nabla p=F,\qquad\operatorname{div}w=0
\]
on the fixed pipe satisfies
\begin{align}
 \|N_0\|_{L^\infty_\gamma}+\sqrt\nu\|N_1\|_{L^2_\gamma}
       +\sqrt\mu\|N_0\|_{L^2_\gamma}
 &\le C(N_0(0)+\mu^{-1/2}\|F\|_{L^2_\gamma L^2}),       \label{enghi:l2}\\
 \sqrt\nu\|N_1\|_{L^\infty_\gamma}
 +\nu\|w\|_{L^2_\gamma H^2}+\|\nabla p\|_{L^2_\gamma L^2}
 &\le C\big(\sqrt\nu\,k_0^{-1}\|w(0)\|_{H^2}
                          +\|F\|_{L^2_\gamma L^2}\big).   \label{enghi:h1}
\end{align}
\end{lemma}
\begin{proof}
Let $\mathcal H_{\ge k_0}$ be the closed solenoidal subspace with zero normal trace and frequencies $|l|\ge k_0$. Its projection commutes with $A$ and with $\mathbb P\mathcal B$ on $D(A)$, where
$\mathcal B w=U\partial_z w+(w_h\cdot\nabla_{\PhysicalPoint}U)e_3$, since both operators commute with axial translations.
Let $P_m$ be the spectral projection onto the first $m$ eigenspaces of $A$ restricted to $\mathcal H_{\ge k_0}$.
For
\[
 (w_m)_t+\nu Aw_m=P_m\mathbb P(F-\mathcal B w_m),
 \qquad w_m(0)=P_mw(0),
\]
both $w_m$ and $Aw_m$ belong to the test space. We suppress $m$
in the two energy estimates.

\emph{Step 1. The $L^2$ estimate.} By the axial periodicity, we have $\Re(U\partial_z w,w)=0$. The shear and the force satisfy
\[
 |((w_h\cdot\nabla_{\PhysicalPoint}U)e_3,w)|
 \le 2\|w_h\|_2\|w_3\|_2\le N_0^2,\qquad
 |(F,w)|\le\tfrac{\mu}{16}N_0^2+4\mu^{-1}\|F\|_2^2 .
\]
Since $\nu N_1^2\ge\nu\|\partial_zw\|_2^2\ge\mu N_0^2$, $\mu\ge2$ and $\gamma=c_1\mu\le\mu/16$, taking the $L^2$ inner product of the equation with $e^{2\gamma t}w$, we get
\begin{align*}
 \tfrac12(e^{2\gamma t}N_0^2)' +\nu e^{2\gamma t}N_1^2
 &\le e^{2\gamma t}\big[(1+\gamma+\tfrac{\mu}{16})N_0^2+4\mu^{-1}\|F\|_2^2\big],\\
 \nu N_1^2-(1+\gamma+\tfrac{\mu}{16})N_0^2
 &\ge \tfrac14\nu N_1^2+\tfrac18\mu N_0^2 .
\end{align*}
Therefore, we have
\[
 \tfrac12(e^{2\gamma t}N_0^2)'+e^{2\gamma t}\big(\tfrac14\nu N_1^2+\tfrac18\mu N_0^2\big)
 \le4\mu^{-1}e^{2\gamma t}\|F\|_2^2 .
\]
Integrating in time, we obtain~\eqref{enghi:l2}. In particular,
\[
 \|N_0\|_{L^2_\gamma}\lesssim\mu^{-1/2}N_0(0)+\mu^{-1}\|F\|_{L^2_\gamma L^2} .
\]

\emph{Step 2. The gradient estimate.} Taking the $L^2$ inner product of the equation with $Aw$, using Lemma~\ref{rw03:transport} for the transport term and bounding the
shear term by $\|\nabla_{\PhysicalPoint} U\|_\infty N_0N_2$, we get
\begin{align*}
 \tfrac12(N_1^2)'+\nu N_2^2
 &\le C N_0N_2+\|F\|_2 N_2
 \le \tfrac{\nu}{2}N_2^2+C\nu^{-1}(N_0^2+\|F\|_2^2),\\
 \gamma N_1^2&=c_1\nu k_0^2N_1^2\le c_1\nu N_2^2 .
\end{align*}
Since $c_1\le1/16$, multiplying by $e^{2\gamma t}$ and integrating in time, we obtain
\begin{align*}
 \sqrt\nu\,\|N_1\|_{L^\infty_\gamma}+\nu\|N_2\|_{L^2_\gamma}
 &\lesssim \sqrt\nu\,N_1(0)+\mu^{-1/2}N_0(0)+(1+\mu^{-1})\|F\|_{L^2_\gamma L^2},\\
 \sqrt\nu\,N_1(0)+\mu^{-1/2}N_0(0)
 &\lesssim \sqrt\nu\,k_0^{-1}\|w(0)\|_{H^2},
\end{align*}
where the second inequality follows from $k_0N_1(0)+k_0^2N_0(0)\lesssim\|w(0)\|_{H^2}$
and $\mu^{-1/2}k_0^{-2}=\mu^{-1}\sqrt\nu\,k_0^{-1}$.

The estimates are uniform in $m$ because
$\|AP_mw(0)\|_2\le\|Aw(0)\|_2$. Moreover,
\[
 \|(w_m)_t\|_2\le \nu\|Aw_m\|_2+\|F\|_2
                  +\|\partial_z w_m\|_2+2\|w_m\|_2.
\]
Consequently we may pass weakly in $L^2(0,T;D(A))\cap H^1(0,T;L^2)$.
The initial trace is $w(0)$, and testing against finite sums of Stokes eigenvectors gives the projected equation in $\mathcal H_{\ge k_0}$. For the difference $d$ of any two solutions on the full pipe the same shear bound gives
$\tfrac12(\|d\|_2^2)'+\nu\|\nabla d\|_2^2\le\|d\|_2^2$.
Thus the limit is unique even without a frequency restriction. We now use $w$ for the limit.

\emph{Step 3. The pressure.} By $Aw=-\Delta w+\nabla\pi_S$, we have $(I-\mathbb P)\Delta w=\nabla\pi_S$.
Applying $I-\mathbb P$ to the equation and using Lemma~\ref{rw03:transport} for $U\partial_z w$, we obtain
\begin{align*}
 \nabla p
 &=\nu\nabla\pi_S+(I-\mathbb P)\big[F-U\partial_z w-(w_h\cdot\nabla_{\PhysicalPoint} U)e_3\big],\\
 \|\nabla p\|_2
 &\le C\nu N_2+\|F\|_2+2\|\nabla_{\PhysicalPoint} U\|_\infty N_0 .
\end{align*}
Taking the $L^2_\gamma$ norm and using~\eqref{enghi:l2}, we obtain~\eqref{enghi:h1}.
\end{proof}

\begin{theorem}[Nonlinear stability on a short-period subspace]\label{rw03:nonlinear}
Assume that $u(0)\in H^2\cap H^1_0$ is solenoidal and invariant under the axial
translation by $2\pi/k_0$, where $k_0$ and $\nu$ are as above.
The data may depend on both transverse coordinates and may have an arbitrary axial
average. Set $\delta=\|u(0)\|_{H^2}$,
$\overline u=P_0u$, $q=u-\overline u$, $\delta_q=\|q(0)\|_{H^2}$ and
$\delta_m=\|\overline u(0)\|_{H^1(D)}$. There exist constants $c,C,c_2>0$,
independent of $\nu$ and $k_0$, such that if $\delta\le c\nu$, then there is a unique
global strong solution, and it satisfies
\begin{align}
 \|q(t)\|_2&\le C e^{-c_1\mu t}\|q(0)\|_2,\qquad
 \|\nabla q\|_{L^\infty_\gamma}+\sqrt\nu\|q\|_{L^2_\gamma H^2}
             \le C\delta_q/k_0,                              \label{enghi:q}\\
 \|u(t)\|_2&\le C e^{-c_1\mu t}\|q(0)\|_2+
 C e^{-c_2\nu t}\nu^{-1}(\delta_m+\delta_q^2/\mu).       \label{enghi:nonlinear}
\end{align}
In particular, the $L^2$ distance to the fixed Poiseuille profile is at most
$C\delta/\nu$ for all times and tends to zero as $t\to\infty$ at each fixed viscosity.
\end{theorem}

We first record two consequences of the periodicity. Let $\tau_h f(\PhysicalPoint,z)=f(\PhysicalPoint,z+h)$ with $h=2\pi/k_0$. Since the equations are invariant under $\tau_h$,
the uniqueness in Lemma~\ref{engaux:local} gives $\tau_hu(t)=u(t)$.
For $l\in\ell_0\mathbb Z$, this implies
\[
 (e^{2\pi il/k_0}-1)u_l(t)=0,\qquad
 q_l(t)\ne0\ \Longrightarrow\ l\in k_0\mathbb Z\setminus\{0\}.
\]
Therefore, the axial frequencies of a product of two such fields also lie in
$k_0\mathbb Z$.

We write $u=\bar u+q$ and $v=\bar u_h$. Since $\bar u$ is independent of $z$,
by $\operatorname{div}q=0$ and the periodicity, we have
\begin{align*}
 P_0[(\bar u\cdot\nabla)q+(q\cdot\nabla)\bar u]&=0,\\
 P_0[(q\cdot\nabla)q_i]
 &=\sum_{j=1}^2\partial_{\PhysicalPoint_j}P_0(q_jq_i)+P_0\partial_z(q_3q_i)
 =\sum_{j=1}^2\partial_{\PhysicalPoint_j}P_0(q_jq_i).
\end{align*}
A horizontal mean velocity $v$ carries fluid across the fixed profile and
produces the axial source $-v\cdot\nabla_{\PhysicalPoint} U$, which is linear in $v$, while the force $G=-P_0(q\cdot\nabla q)$ on the mean is quadratic in the fluctuations.
To estimate the two contributions separately, we let $a_s$ start from zero and be driven
by $-v\cdot\nabla_{\PhysicalPoint} U$, and we set $a_r=\bar u_3-a_s$. The averaged equations give
\begin{align*}
 v_t-\nu\Delta_{\PhysicalPoint} v+v\cdot\nabla_{\PhysicalPoint}v+\nabla_{\PhysicalPoint} p_m&=G_h,
                   &\operatorname{div}_{\PhysicalPoint} v&=0,\\
 (\partial_t-\nu\Delta_{\PhysicalPoint})a_s&=-v\cdot\nabla_{\PhysicalPoint}(U+a_s),
                   &a_s(0)&=0,\\
 (\partial_t-\nu\Delta_{\PhysicalPoint})a_r&=-v\cdot\nabla_{\PhysicalPoint} a_r+G_3,
                   &a_r(0)&=\overline u_3(0).
\end{align*}
All three fields have zero wall trace. Since the imposed pressure gradient
has been subtracted, the remaining pressure is periodic in $z$, and its
axial derivative has zero mean.
Let $M_r=(v,a_r)$ and $B=U+a_s$. On each compact interval $[0,T]$ of existence of the strong solution, $v=P_0u_h$ belongs to $C_tH^1_0(D)$ by axial averaging. The construction in Step~1 of Lemma~\ref{rw03:streak} uses only this regularity of $v$. In particular, $a_s$ is defined before any smallness assumption is made, and $a_r=\bar u_3-a_s$ belongs to $C_tH^1_0\cap L^2_t H^2$ with $\partial_t a_r\in L^2_tL^2$.
We make the bootstrap assumption
\begin{equation}\label{enghi:boot}
 \|M_r\|_{L^\infty H^1(D)}+\|q\|_{L^\infty H^1(\Omega)}
           \le \varepsilon_*\nu,\qquad
 \|\nabla_{\PhysicalPoint} a_s\|_{L^\infty L^\infty(D)}\le\varepsilon_* ,
\end{equation}
where $\varepsilon_*>0$ will be chosen independently of $k_0,\nu$.

\begin{lemma}[Decay of the fluctuations and forcing of the mean]\label{rw03:stress}
Under \eqref{enghi:boot}, the fluctuating velocity satisfies \eqref{enghi:q}, and
for $\omega=c_2\nu\le\gamma$, its Reynolds stress satisfies
\begin{equation}
 \|G\|_{L^2_\omega L^2(D)}
 \le C\|q\|_{L^\infty H^1}\|q\|_{L^2_\omega H^2}
 \le C\delta_q^2/(k_0^2\sqrt\nu).                       \label{enghi:stress}
\end{equation}
\end{lemma}
\begin{proof}
\emph{Step 1. The $L^2$ estimate.} We write $N_0=\|q\|_2$, $N_1=\|\nabla q\|_2$ and $N_2=\|Aq\|_2$. Subtracting the axial average from the perturbation equation and writing $p_q=P_{\ne}p$, we get
\begin{align*}
 q_t-\nu\Delta q+\nabla p_q
 &=-B\partial_zq-(q_h\cdot\nabla_{\PhysicalPoint}B)e_3
     -(M_r\cdot\nabla)q-(q_h\cdot\nabla_{\PhysicalPoint})M_r-P_{\ne}(q\cdot\nabla q).
\end{align*}
We take the $L^2$ inner product with $q$. The axial means on the right-hand side do not contribute. Since
$\operatorname{div}(Be_3+M_r+q)=0$ and the normal trace vanishes, we have
\[
 ((Be_3+M_r+q)\cdot\nabla q,q)
 =\tfrac12\int_{\partial\Omega}|q|^2(Be_3+M_r+q)\cdot n=0 .
\]
The two remaining terms satisfy
\begin{align*}
 |(q_h\cdot\nabla_{\PhysicalPoint} B,q_3)|
 &\le (2+\varepsilon_*)\|q_h\|_2\|q_3\|_2
 \le(1+\varepsilon_*/2)N_0^2,\\
 |(q_h\cdot\nabla_{\PhysicalPoint}M_r,q)|
 &\le L_z^{1/2}\|\nabla_{\PhysicalPoint} M_r\|_{L^2(D)}\|q\|_{L^4(\Omega)}^2
 \le C\varepsilon_*\nu N_1^2 .
\end{align*}
With $c_1\le 1/16$, we choose $\varepsilon_*>0$ small enough that
$(1+\varepsilon_*)/2+C\varepsilon_*+c_1\le3/4$.
Since $N_0^2\le\nu N_1^2/\mu$, $\gamma N_0^2\le c_1\nu N_1^2$ and $\mu\ge2$, the
viscous term remains on the left-hand side with the factor
\[
 \eta=1-C\varepsilon_*-(1+\varepsilon_*/2)/\mu-c_1\ge1/4 .
\]
Together with $\nu N_1^2\ge\mu N_0^2$, this gives
\begin{gather*}
 \tfrac12(e^{2\gamma t}N_0^2)'+\eta\nu e^{2\gamma t}N_1^2\le0,\\
 e^{2\gamma t}N_0(t)^2+
 \tfrac14\int_0^t e^{2\gamma s}(\nu N_1(s)^2+\mu N_0(s)^2)\,ds\le N_0(0)^2 .
\end{gather*}

\emph{Step 2. The gradient estimate.} Next, we take the $L^2$ inner product with $Aq$. Since $P_0 A q=A P_0 q=0$,
\[
 (P_{\ne}(q\cdot\nabla q),Aq)=(q\cdot\nabla q,Aq).
\]
By Lemma~\ref{rw03:transport} and~\eqref{enghi:boot}, we have
\[
 |\Re(B\partial_z q,Aq)|+|((q_h\cdot\nabla_{\PhysicalPoint} B)e_3,Aq)|
 \le C\|\nabla_{\PhysicalPoint} B\|_\infty N_0N_2\le CN_0N_2 .
\]
By \eqref{enghi:stokes} and the Sobolev embedding, we have $\|\nabla q\|_6+\|q\|_\infty\lesssim N_2$. Since $M_r$ is independent of $z$, we get
\begin{align*}
 \|(M_r+q)\cdot\nabla q\|_2
 &\le (\|M_r\|_3+\|q\|_3)\|\nabla q\|_6
 \le C\varepsilon_*\nu N_2,\\
 \|(q_h\cdot\nabla_{\PhysicalPoint})M_r\|_2
 &\le \|q\|_\infty L_z^{1/2}\|\nabla_{\PhysicalPoint} M_r\|_{L^2(D)}
 \le C\varepsilon_*\nu N_2 .
\end{align*}
Thus, the right-hand side of the energy identity is bounded by $C\varepsilon_*\nu N_2^2+CN_0N_2$.
We reduce $\varepsilon_*$ so that $C\varepsilon_*\le1/4$. Since $c_1\le1/16$,
\[
 CN_0N_2\le\tfrac14\nu N_2^2+C'\nu^{-1}N_0^2,\qquad
 \gamma N_1^2\le c_1\nu N_2^2,\qquad
 1-C\varepsilon_*-\tfrac14-c_1\ge\tfrac7{16}.
\]
We obtain
\[
 (e^{2\gamma t}N_1^2)' +c\nu e^{2\gamma t}N_2^2
 \le C\nu^{-1}e^{2\gamma t}N_0^2 .
\]
Since $\|N_0\|_{L^2_\gamma}\lesssim\mu^{-1/2} N_0(0)$ by Step~1, integrating in time, we get
\begin{align*}
 \|N_1\|_{L^\infty_\gamma}+\sqrt\nu\|N_2\|_{L^2_\gamma}
 &\lesssim N_1(0)+(\nu\mu)^{-1/2}N_0(0)\\
 &\lesssim k_0^{-1}\delta_q+(\nu\mu)^{-1/2} k_0^{-2}\delta_q
  =(1+\mu^{-1})k_0^{-1}\delta_q .
\end{align*}

\emph{Step 3. The Reynolds stress.} By Jensen's inequality for the axial average and the Sobolev inequality, we have
\begin{align*}
 \|G(t)\|_{L^2(D)}
 &\le L_z^{-1/2}\|q\cdot\nabla q\|_{L^2(\Omega)}
 \le C\|q\|_\infty\|\nabla q\|_2\le C N_2N_1,\\
 \|G\|_{L^2_\omega L^2(D)}
 &\le C\|N_1\|_{L^\infty}\|N_2\|_{L^2_\gamma}
 \le C(\delta_q/k_0)^2/\sqrt\nu .
\end{align*}
This completes the proof of the lemma.
\end{proof}

\begin{lemma}[The horizontal mean and transported axial remainder]\label{rw03:mean}
Under \eqref{enghi:boot}, for sufficiently small $c_2>0$, we have
\begin{equation}
 \|M_r\|_{L^\infty_\omega H^1(D)}
 +\sqrt\nu\|M_r\|_{L^2_\omega H^2(D)}
 \le C(\delta_m+\nu^{-1/2}\|G\|_{L^2_\omega L^2(D)})
 \le C(\delta_m+\delta_q^2/\mu)=:E_m .                   \label{enghi:mean}
\end{equation}
\end{lemma}
\begin{proof}
Let $A_D$ denote the disk Stokes operator, and set $\mathcal A M_r=(A_Dv,-\Delta_{\PhysicalPoint}a_r)$ and
\[
 N_{\mathrm m,1}^2=\|\nabla v\|_2^2+\|\nabla a_r\|_2^2,\qquad
 N_{\mathrm m,2}^2=\|A_Dv\|_2^2+\|\Delta_{\PhysicalPoint}a_r\|_2^2 .
\]
For $w=v,a_r$, by the two-dimensional Sobolev inequality, we have
\[
 \|v\cdot\nabla_{\PhysicalPoint} w\|_2\le\|v\|_4\|\nabla_{\PhysicalPoint} w\|_4
 \le C\|v\|_{H^1(D)}\|w\|_{H^2(D)} .
\]
Taking the $L^2$ inner products of the disk equations with $A_Dv$ and $-\Delta_{\PhysicalPoint} a_r$, we get
\[
 \tfrac12(N_{\mathrm m,1}^2)' +\nu N_{\mathrm m,2}^2
 =(G,\mathcal A M_r)-((v\cdot\nabla_{\PhysicalPoint})M_r,\mathcal A M_r).
\]
By elliptic regularity on the disk and the Poincar\'e inequality, we have $\|M_r\|_{H^2}\lesssim N_{\mathrm m,2}$ and
$N_{\mathrm m,1}\le C_D N_{\mathrm m,2}$, which give
\begin{align*}
 |((v\cdot\nabla_{\PhysicalPoint})M_r,\mathcal A M_r)|+\omega N_{\mathrm m,1}^2
 &\le(C\varepsilon_*+c_2 C_D^2)\nu N_{\mathrm m,2}^2,\\
 |(G,\mathcal A M_r)|&\le \tfrac{\nu}{4}N_{\mathrm m,2}^2+\nu^{-1}\|G\|_2^2 .
\end{align*}
Taking $\varepsilon_*$ and $c_2$ small enough so that $C\varepsilon_*+c_2 C_D^2\le1/4$, multiplying by $2e^{2\omega t}$ and integrating in time, we obtain
\[
 e^{2\omega t}N_{\mathrm m,1}(t)^2+\nu\int_0^t e^{2\omega s}N_{\mathrm m,2}(s)^2\,ds
 \le N_{\mathrm m,1}(0)^2+2\nu^{-1}\|G\|_{L^2_\omega L^2(D)}^2 .
\]
By Lemma~\ref{rw03:stress}, we have
\[
 \nu^{-1/2}\|G\|_{L^2_\omega L^2}
 \le C\nu^{-1/2}
   \frac{\delta_q}{k_0}
   \frac{\delta_q}{k_0\sqrt\nu}
 = C\frac{\delta_q^2}{\nu k_0^2}
 = C\frac{\delta_q^2}{\mu}.
\]
Since $N_{\mathrm m,1}(0)\lesssim\|\overline u(0)\|_{H^1(D)}=\delta_m$, $\|M_r\|_{H^1}\lesssim N_{\mathrm m,1}$ and $\|M_r\|_{H^2}\lesssim N_{\mathrm m,2}$, this proves~\eqref{enghi:mean}.
\end{proof}

\begin{lemma}[The axial streak from the disk heat equation]\label{rw03:streak}
On each compact interval of existence of the physical strong solution, the disk equation for $a_s$ with zero initial data has a unique solution in
$C_tH^1_0\cap L^2_tH^2\cap L^\infty_t W^{1,\infty}$.
If \eqref{enghi:mean} holds and $CE_m/\nu\le1/2$, it satisfies
\[
 \|e^{\omega t}a_s\|_{L^\infty W^{1,\infty}(D)}\le C E_m/\nu,
 \qquad 0<c_2<c_D/2 .
\]
\end{lemma}
\begin{proof}
\emph{Step 1. Construction of the streak.} Let $\sigma=\nu t$,
$a(\sigma)=a_s(\sigma/\nu)$ and $V(\sigma)=v(\sigma/\nu)/\nu$. By the chain
rule, we have
\[
 (\partial_\sigma-\Delta_{\PhysicalPoint})a
 =-V\cdot\nabla_{\PhysicalPoint}(U+a),\qquad a(0)=0,\qquad a|_{\partial D}=0 .
\]
Let $S_D(r)=e^{r\Delta_D}$ be the Dirichlet
heat semigroup on the disk. By Duhamel's formula, we get
\[
 a(\sigma)=\mathcal T a(\sigma),\qquad
 \mathcal T f(\sigma)=-\int_0^\sigma S_D(r)
    [V\cdot\nabla_{\PhysicalPoint}(U+f)](\sigma-r)\,dr .
\]
On $0\le\sigma\le\nu T$, let $M=\sup_\sigma\|V(\sigma)\|_{H^1(D)}$.
By $H^1(D)\hookrightarrow L^4(D)$ and Lemma~\ref{engaux:heat}, we have
\begin{align*}
 \|S_D(r)h\|_{W^{1,\infty}}&\le K(r)\|h\|_4,\qquad
 K(r)=C(1+r^{-3/4})e^{-c_Dr},\\
 \|V\cdot\nabla_{\PhysicalPoint} f\|_4&\le CM\|f\|_{W^{1,\infty}} .
\end{align*}
For $\lambda>0$, we write
$\|f\|_\lambda=\sup_\sigma e^{-\lambda\sigma}\|f(\sigma)\|_{W^{1,\infty}}$.
Then
\[
 \|\mathcal T f-\mathcal T g\|_\lambda\le
 CM\|f-g\|_\lambda\int_0^\infty e^{-\lambda r}K(r)\,dr .
\]
For every $\lambda>-c_D$, we have
\[
 \int_0^\infty e^{-\lambda r}K(r)\,dr
 =C\left((c_D+\lambda)^{-1}
     +\Gamma(1/4)(c_D+\lambda)^{-1/4}\right).
\]
Taking $\lambda$ large enough so that $CM\|e^{-\lambda r}K\|_1\le1/2$, we find that $\mathcal T$ is a contraction for the norm $\|\cdot\|_\lambda$.
For $f\in C([0,\nu T];W^{1,\infty}(D))$, the source $F=V\cdot\nabla_{\PhysicalPoint}(U+f)$ belongs to $C_\sigma L^4$. For fixed $\sigma$ and $r\ge r_0>0$, the integrand
\[
 S_D(r_0/2)S_D(r-r_0/2)F(\sigma-r)
\]
is continuous in $W^{1,\infty}$ by strong continuity on $L^2$ and the positive-time $L^2$ to $W^{1,\infty}$ estimate in the proof of Lemma~\ref{engaux:heat}. The omitted integral at $r=0$ is bounded by $\|F\|_{L^\infty L^4}\int_0^{r_0}K(r)\,dr\to0$, so the integral exists in this norm.
For $h>0$ with $\sigma+h\le\nu T$, we have
\[
 \|\mathcal T f(\sigma+h)-\mathcal T f(\sigma)\|_{W^{1,\infty}}
 \le \|K\|_1\!\sup_{|s-s'|\le h}\|F(s)-F(s')\|_4
      +\|F\|_{L^\infty L^4}\int_\sigma^{\sigma+h}K(r)\,dr .
\]
Both terms tend to zero as $h\downarrow0$, also at $\sigma=0$. By the contraction mapping principle, there is a solution
$a\in C([0,\nu T];W^{1,\infty})$. Any two bounded mild solutions satisfy
$\|a_1-a_2\|_\lambda\le\tfrac12\|a_1-a_2\|_\lambda$, so that they coincide.
In physical time, we have $f_s=-v\cdot\nabla_{\PhysicalPoint}(U+a_s)\in L^2_tL^2$, and
the energy identity for the Dirichlet heat equation gives
\[
 \|\nabla_{\PhysicalPoint} a_s(t)\|_2^2+\nu\int_0^t\|\Delta_{\PhysicalPoint} a_s\|_2^2\,dy
 \le \nu^{-1}\int_0^t\|f_s\|_2^2\,dy,\qquad
 \partial_ta_s=\nu\Delta_{\PhysicalPoint}a_s+f_s\in L^2_tL^2 .
\]
Therefore, $a_s\in C_tH^1_0\cap L^2_tH^2$.

\emph{Step 2. The uniform bound.} Let $M_+=\sup_\sigma e^{c_2\sigma}\|V(\sigma)\|_{H^1}$
and $H_+=\sup_\sigma e^{c_2\sigma}\|a(\sigma)\|_{W^{1,\infty}}$.
The two terms of the source satisfy
\[
 e^{c_2s}\|V(s)\cdot\nabla_{\PhysicalPoint} U\|_4\le C M_+,\qquad
 e^{c_2s}\|V(s)\cdot\nabla_{\PhysicalPoint} a(s)\|_4\le C M H_+ .
\]
By $e^{c_2\sigma}=e^{c_2r}e^{c_2(\sigma-r)}$, Duhamel's formula and \eqref{enghi:mean}, we obtain
\[
 H_+\le C\|e^{c_2r}K(r)\|_{L^1_r}(M_++M H_+),\qquad
 M\le M_+\le E_m/\nu .
\]
Taking $\lambda=-c_2$ in the kernel integral and using $c_D-c_2\ge c_D/2$, we see that $\|e^{c_2r}K(r)\|_{L^1_r}$ is bounded by a constant depending only on $c_D$. Therefore,
\[
 H_+\le C_0(E_m/\nu)+C_0(E_m/\nu)H_+,\qquad
 C_0E_m/\nu\le\tfrac12\ \Longrightarrow\ H_+\le 2C_0E_m/\nu .
\]
Since $c_2\sigma=\omega t$, this completes the proof of the lemma.
\end{proof}

\begin{proof}[Proof of Theorem~\ref{rw03:nonlinear}]
At $t=0$, we have $\|M_r(0)\|_{H^1}+\|q(0)\|_{H^1}\lesssim\delta$ and $a_s(0)=0$.
Fix $c_1$ as above and choose
\[
 0<c_2\le\min\{2c_1,c_D/4,(8C_D^2)^{-1}\}.
\]
Then $\omega=c_2\nu\le2c_1\le c_1\mu=\gamma$. Choose $\varepsilon_*$ sufficiently small for Lemmas~\ref{rw03:stress} and~\ref{rw03:mean}. On an interval satisfying \eqref{enghi:boot}, those lemmas give, for $\delta\le c\nu$,
\[
 E_m/\nu\le C\big(L_z^{-1/2}c+c^2\nu/\mu\big)
          \le C\big(L_z^{-1/2}c+c^2/2\big).
\]
We choose $0<c\le1$ small enough that $C_0 E_m/\nu\le1/2$ in Step~2 of Lemma~\ref{rw03:streak}. This gives
\begin{align*}
 \|M_r\|_{L^\infty H^1}+\|q\|_{L^\infty H^1}
 &\le C(\delta_m+\delta_q^2/\mu+\delta_q/k_0)\le C'c\nu,\\
 \|\nabla_{\PhysicalPoint} a_s\|_{L^\infty L^\infty}
 &\le C\nu^{-1}(\delta_m+\delta_q^2/\mu)\le C'c .
\end{align*}
Reducing $c$ again gives $C'c<\varepsilon_*/2$ and strict inequalities at time zero. Thus, on an interval where~\eqref{enghi:boot} holds, the left-hand sides of \eqref{enghi:boot} are
at most half of the assumed bounds. Since $u$ is continuous in $H^1$
and $a_s$ is continuous in $W^{1,\infty}$, there is no first time at which equality holds in~\eqref{enghi:boot}.
Therefore, \eqref{enghi:boot} holds on every finite interval of existence, and
\[
 \|u(t)\|_{H^1(\Omega)}
 \le \|q(t)\|_{H^1(\Omega)}
  +L_z^{1/2}\bigl(\|M_r(t)\|_{H^1(D)}+\|a_s(t)\|_{H^1(D)}\bigr)
 \le C(\varepsilon_*\nu+\varepsilon_*) .
\]
By Lemma~\ref{engaux:local}, the solution is global. Since
$\omega=c_2\nu\le \gamma$ and $0<\nu\le1$, combining the decay bounds, we obtain
\begin{align*}
 \|u(t)\|_2
 &\le e^{-\gamma t}\|q(0)\|_2+C e^{-\omega t}(E_m+E_m/\nu)\\
 &\le e^{-\gamma t}\|q(0)\|_2+C e^{-c_2\nu t}\nu^{-1}
       (\delta_m+\delta_q^2/\mu).
\end{align*}
This completes the proof of the theorem.
\end{proof}

We conclude with a remark on the normalization. For the single period cell $\Omega_{k_0}=D\times(0,2\pi/k_0)$, let
$m=k_0/\ell_0$. By periodicity, we have, for $j=0,1,2$,
\[
 \|u\|_{H^j(\Omega)}^2=m\|u\|_{H^j(\Omega_{k_0})}^2 .
\]
Thus, with Lebesgue measure on the cell, the initial smallness condition becomes
$\|u(0)\|_{H^2(\Omega_{k_0})}\le c\nu(\ell_0/k_0)^{1/2}$.

\begin{proof}[Proof of Theorem~\ref{eng:short}]
We return to the notation of Theorem~\ref{eng:short}, so that $u$ is
the total velocity. In Theorem~\ref{rw03:nonlinear} the perturbation is
$u-U_P$. Hence $q=P_{\ne}u$, $\delta_q=\delta_n$ and
$\delta_m\le L_z^{-1/2}\delta_a$, which gives the two bounds on the
original pipe. In particular, for any admissible $k_0=k_0(\nu)$ and any family with $\delta=o(\nu)$, global existence follows for small $\nu$ and
\[
 \sup_{t\ge0}\|u(t)-U_P\|_2\le
 C\left(\delta+\frac{\delta}{\nu}+\frac{\delta^2}{2\nu}\right)
 \longrightarrow0 .
\]

Fix $0<\beta<\sigma<1$ and set $d=\nu^\sigma$. For any admissible
$k_0(\nu)$, the axially independent data $h_0^\nu=(dV_q,0)$ of
Lemma~\ref{rw02:turn} belong to the corresponding periodicity class.
By \eqref{engsh:depart},
\[
 \delta_n=0,\qquad \delta_a\asymp\nu^\sigma=o(\nu^\beta),\qquad
 \|u^\nu(\pi/d)-U_P\|_2\ge L_z^{1/2}(D_*-C\nu^{1-\sigma}) .
\]
The lower bound tends to $L_z^{1/2}D_*>0$, uniformly in the choice of
$k_0(\nu)$. This proves sharpness in Definition~\ref{eng:criterion}.
\end{proof}

\section[Sharpness for the fixed profile]{Sharpness for the distance to the fixed profile}\label{engsh:section}
In this section, we prove Theorem~\ref{eng:lower}. The construction is based on the comparison of two time scales. A transverse velocity of size $d$ moves the fluid over a distance of order one in a time of order $d^{-1}$, while the diffusion across the unit disk takes a time of order $\nu^{-1}$.
When $d=\nu^\gamma$ with $0<\gamma<1$, the ratio of these times satisfies
\[
 \frac{d^{-1}}{\nu^{-1}}=\frac{\nu}{d}=\nu^{1-\gamma}\longrightarrow0 .
\]
In the inviscid comparison flow the core of an off-center vortex
makes half a turn in time $\pi/d$. If $q$ is its center, then
\[
 W(q+y)-W(q-y)=-4q\cdot y .
\]
This difference has positive $L^2$ norm on the core. We estimate
the viscous error over this half-turn to obtain the lower bound.

All three-dimensional norms are taken over the fixed axial period $L_z$; for a $z$-independent field, the norms on the pipe and on the disk differ by the factor $L_z^{1/2}$.

\subsection{The mean flow and its viscous time scale}
Let $u=(H,W+g)$ be independent of $z$, where $H=(u_1,u_2)$ is the
velocity in the cross-section and $g=u_3-W$ is the perturbation of the axial velocity.
Since the axial force is $4\nu$ and $\Delta W=-4$, the constant terms $4\nu+\nu\Delta W$ cancel,
and the horizontal and axial equations become
\begin{equation}\label{engsh:tri}
 \begin{aligned}
 H_t+H\cdot\nabla H-\nu\Delta H+\nabla p&=0, &\operatorname{div}H&=0,\\
 g_t+H\cdot\nabla g-\nu\Delta g&=-H\cdot\nabla W,
 &H|_{\partial D}=g|_{\partial D}&=0 .
 \end{aligned}
\end{equation}

\begin{lemma}[Transport by a decaying crossflow]\label{rw02:mean}
Let $0<\nu\le1$, and let $\lambda_D$ be the first Dirichlet eigenvalue of $-\Delta$ on $D$. For $H^2$ data satisfying the no-slip condition and $\operatorname{div}H(0)=0$, system~\eqref{engsh:tri} has a global strong solution, and
\begin{equation}\label{engsh:upper}
 \begin{aligned}
 \|H(t)\|_2&\le e^{-\nu\lambda_Dt}\|H(0)\|_2,\\
 \|g(t)\|_2&\le e^{-\nu\lambda_Dt}
       \big(\|g(0)\|_2+2t\|H(0)\|_2\big).
 \end{aligned}
\end{equation}
For each fixed $\nu$, $(H,g)\in L^2(0,\infty;H^2(D))$.
\end{lemma}
\begin{proof}
\emph{Step 1. The $L^2$ estimates.} Extend the data constantly in $z$ to the fixed pipe. Uniqueness in Lemma~\ref{engaux:local} applied to each axial translate gives a local solution independent of $z$. The periodic pressure has zero mean axial derivative, so its axial average gives \eqref{engsh:tri}. Conversely, extending a solution of \eqref{engsh:tri} and its pressure constantly in $z$ gives a solution on the pipe. In the estimates for $(H,g)$ all norms are on $D$.

Since $\operatorname{div}H=0$ and $H\cdot n=0$ on $\partial D$, integrating by parts, we have, for a scalar or vector field $f$,
\[
 (H\cdot\nabla f,f)
 =\tfrac12\int_{\partial D}(H\cdot n)|f|^2
      -\tfrac12\int_D(\operatorname{div}H)|f|^2=0 .
\]
Similarly, $(\nabla p,H)=0$. Taking the $L^2$ inner products of~\eqref{engsh:tri} with $H$ and $g$ and using $\|\nabla g\|_2^2\ge\lambda_D\|g\|_2^2$ and $|\nabla W|\le2$, we get
\begin{align*}
 \tfrac12(\|H\|_2^2)' +\nu\|\nabla H\|_2^2 &=0,\\
 \tfrac12(\|g\|_2^2)' +\nu\lambda_D\|g\|_2^2
 &\le -(H\cdot\nabla W,g)\le 2\|H\|_2\|g\|_2 .
\end{align*}
By the Poincar\'e inequality, the first identity gives $\|H(t)\|_2\le e^{-\nu\lambda_Dt}\|H(0)\|_2$.
Let $G_\varepsilon=(\|g\|_2^2+\varepsilon^2)^{1/2}$. By $G_\varepsilon G_\varepsilon'=\tfrac12(\|g\|_2^2)'$ and
$\|g\|_2^2/G_\varepsilon=G_\varepsilon-\varepsilon^2/G_\varepsilon$, dividing the second inequality by $G_\varepsilon$, we get
\[
 G_\varepsilon'+\nu\lambda_D G_\varepsilon
 \le 2\|H\|_2+\nu\lambda_D\varepsilon .
\]
Multiplying by $e^{\nu\lambda_Dt}$, integrating in time, letting $\varepsilon\downarrow0$ and
using the bound for $\|H(s)\|_2$, we obtain
\[
 e^{\nu\lambda_Dt}\|g(t)\|_2-\|g(0)\|_2
 \le 2\int_0^t e^{\nu\lambda_Ds}\|H(s)\|_2\,ds
 \le 2t\|H(0)\|_2 .
\]
This proves~\eqref{engsh:upper}. In particular,
\[
 \sup_{t\ge0}\|g(t)\|_2
 \le \|g(0)\|_2+\frac{2}{e\lambda_D}\frac{\|H(0)\|_2}{\nu},
 \qquad
 \sup_{t\ge0}t e^{-\nu\lambda_Dt}=(e\nu\lambda_D)^{-1}.
\]

\emph{Step 2. The $H^1$ estimates.} Let $A_D$ be the disk Stokes operator, $E_H=\|\nabla H\|_2^2$ and $E_g=\|\nabla g\|_2^2$.
We take the $L^2$ inner products of the horizontal equation with $A_DH$ and of the axial equation with $-\Delta g$.
For $w=H_i,g$, the wall condition gives
$\int_D\partial_j w=\int_{\partial D}w n_j=0$.
Thus Poincar\'e's inequality and interpolation on the disk give
\[
 \|w\|_4^2\lesssim\|w\|_2\|\nabla w\|_2,\qquad
 \|\nabla w\|_4^2\lesssim\|\nabla w\|_2\|\nabla^2w\|_2 .
\]
By Lemma~\ref{engaux:stokes} and Dirichlet regularity, we have
\begin{align*}
 |(H\cdot\nabla H,A_DH)|
 &\le \|H\|_4\|\nabla H\|_4\|A_DH\|_2
 \le C\|H\|_2^{1/2}E_H^{1/2}\|A_DH\|_2^{3/2},\\
 |(H\cdot\nabla g,\Delta g)|
 &\le C\|H\|_4 E_g^{1/4}\|\Delta g\|_2^{3/2},\\
 |(H\cdot\nabla W,\Delta g)|
 &\le 2\|H\|_2\|\Delta g\|_2 .
\end{align*}
By Young's inequality, we get
\begin{align*}
 E_H'+\nu\|A_DH\|_2^2&\le C\nu^{-3}\|H\|_2^2 E_H^2,\\
 E_g'+\nu\|\Delta g\|_2^2&\le C\nu^{-3}\|H\|_4^4 E_g+C\nu^{-1}\|H\|_2^2 .
\end{align*}
Let $L=C\nu^{-3}(\|H\|_2^2E_H+\|H\|_4^4)$ and $J(t)=\int_0^tL$.
By $\|H\|_4^4\lesssim\|H\|_2^2E_H$, $\|H\|_2\le\|H(0)\|_2$ and $\nu\int_0^tE_H\le\tfrac12\|H(0)\|_2^2$, we have
\[
 J(t)\le C\nu^{-3}\|H(0)\|_2^2\int_0^t E_H
 \le C\nu^{-4}\|H(0)\|_2^4 .
\]
Adding the two differential inequalities, multiplying by $e^{-J}$ and using~\eqref{engsh:upper}, we obtain
\begin{align*}
 &e^{-J(t)}(E_H+E_g)(t)
  +\nu\int_0^t e^{-J(s)}(\|A_DH\|_2^2+\|\Delta g\|_2^2)\,ds\\
 &\hspace{1.5em}\le (E_H+E_g)(0)+C\nu^{-1}\int_0^t\|H(s)\|_2^2ds
 \le (E_H+E_g)(0)+C\nu^{-2}\|H(0)\|_2^2 .
\end{align*}
For fixed $\nu$, the bound on $J$ is uniform in time. By Lemma~\ref{engaux:local}, the solution is global,
and elliptic regularity on the disk gives the $L^2_tH^2$ bound.
\end{proof}

\begin{lemma}[Amplification at the scale $\nu$]\label{rw02:viscous}
Let $V\in C_c^\infty(D;\mathbb R^2)$ be solenoidal with $\varphi=-V\cdot\nabla W\not\equiv0$. There exist $S,c_*>0$, depending only on $V$, such that, for every $0<a\le1$, the solution with initial data $(a\nu V,W)$ satisfies
\[
 \|u_3(S/\nu)-W\|_2\ge c_* a .
\]
\end{lemma}
\begin{proof}
Let $(H_a,g_a)$ solve~\eqref{engsh:tri} with unit viscosity and initial data $(H_a(0),g_a(0))=(aV,0)$, in the time variable $s$. In the variables $(H,g)$ the initial data are $(a\nu V,0)$. The solution with viscosity $\nu$ is
\[
 H^\nu(t)=\nu H_a(\nu t),\qquad g^\nu(t)=g_a(\nu t),\qquad p^\nu(t)=\nu^2p_a(\nu t).
\]

Let $e=H_a-aV$. Since $V$ is independent of time, we have
\begin{align*}
 (\partial_s+H_a\cdot\nabla-\Delta)e+\nabla p_a
 &=-a(e\cdot\nabla)V+a\Delta V-a^2(V\cdot\nabla)V,\\
 \tfrac{d}{ds}\|e\|_2
 &\le a\|\nabla V\|_\infty\|e\|_2+a\|\Delta V\|_2
       +a^2\|V\cdot\nabla V\|_2 .
\end{align*}
Let $M=\|\nabla V\|_\infty$ and $N=\|\Delta V\|_2+\|V\cdot\nabla V\|_2$.
For $0\le s\le1$ and $0<a\le1$, by Gronwall's inequality and~\eqref{engsh:upper}, we get
\[
 \|e(s)\|_2\le aN\int_0^s e^{aM(s-\sigma)}\,d\sigma\le aNe^Ms,
 \qquad \|g_a(s)\|_2\le 2as e^{-\lambda_Ds}\|V\|_2 .
\]
Next, we take the $L^2$ inner product of the equation for $g_a$ with $\varphi=-V\cdot\nabla W$.
Since $H_a\cdot\nabla W=aV\cdot\nabla W+e\cdot\nabla W$ and $\varphi$ has compact support, integrating by parts, we get
\begin{align*}
 \partial_s(g_a,\varphi)-a\|\varphi\|_2^2
 &=(g_a,\Delta\varphi)+(g_a,H_a\cdot\nabla\varphi)
       -(e\cdot\nabla W,\varphi),\\
 \big|\partial_s(g_a,\varphi)-a\|\varphi\|_2^2\big|
 &\le \|g_a\|_2\big(\|\Delta\varphi\|_2+\|H_a\|_2\|\nabla\varphi\|_\infty\big)
       +\|e\|_2\|\varphi\nabla W\|_2\le Cas .
\end{align*}
We take $0<S\le1$ such that $CS\le\|\varphi\|_2^2/2$. Since $g_a(0)=0$, we obtain
\[
 (g_a(S),\varphi)
  =\int_0^S\partial_s(g_a,\varphi)\,ds
  \ge\int_0^S a\big(\|\varphi\|_2^2-Cs\big)\,ds
  \ge\tfrac12 aS\|\varphi\|_2^2 .
\]
By the Cauchy--Schwarz inequality and $g^\nu(S/\nu)=g_a(S)$, we conclude that
\[
 \|u_3(S/\nu)-W\|_{L^2(D)}=\|g_a(S)\|_2\ge\tfrac12aS\|\varphi\|_2=c_*a,\qquad c_*=\tfrac12S\|\varphi\|_2 .
\]
Such fields exist: for example, $V=\nabla^\perp(\PhysicalPoint_2\chi(|\PhysicalPoint|^2))$, with a smooth cutoff $\chi$ equal to one near the origin, satisfies $V\cdot\nabla W\not\equiv0$.
\end{proof}

\subsection{An off-center vortex}
Let $q\ne0$ and $0<r_*<r^*$ satisfy $\overline{B(q,r^*)}\subset D$.
Choose $\chi\in C^\infty([0,\infty))$ and define $V_q$ by
\[
 V_q(\PhysicalPoint)=\chi(|\PhysicalPoint-q|^2)(\PhysicalPoint-q)^\perp,\qquad
 \chi=1\text{ on }[0,r_*^2],\quad \chi=0\text{ on }[(r^*)^2,\infty).
\]

Let $y=\PhysicalPoint-q$ and $J(y_1,y_2)=(-y_2,y_1)$. By
$(Jy)\cdot y=0$, $\operatorname{tr}J=0$ and $J^2=-I$, we have
\begin{align*}
 \operatorname{div} V_q
 &=2\chi'(|y|^2)y\cdot Jy+\chi(|y|^2)\operatorname{tr}J=0,\\
 (V_q\cdot\nabla)V_q
 &=2\chi'(|y|^2)(V_q\cdot y)Jy+\chi(|y|^2)JV_q
 =-\chi(|y|^2)^2y=-\nabla P_q,\\
 P_q(\PhysicalPoint)&=\tfrac12\int_0^{|y|^2}\chi(\sigma)^2\,d\sigma .
\end{align*}
Thus, $V_q$ is a stationary solution of the Euler equations which vanishes near the wall.
\begin{lemma}[A half-turn of the transported profile]\label{rw02:turn}
Let $u(0)=(dV_q,W)$ with $0<d\le1$. There exist constants $D_*,C>0$, independent of $d$ and $\nu$, such that
\begin{equation}\label{engsh:depart}
 \|u_3(\pi/d)-W\|_{L^2(D)}\ge D_*-C\nu/d .
\end{equation}
\end{lemma}
\begin{proof}
\emph{Step 1. Rescaling.} We measure the
time by the inviscid angle $s=dt$ and write
$u=(dH^\mu(s),Z^\mu(s))$, $p=d^2p^\mu(s)$ and $\mu=\nu/d$. Dividing the horizontal equations by $d^2$ and the axial equation by $d$, we get
\begin{align*}
 \partial_sH^\mu+H^\mu\cdot\nabla H^\mu-\mu\Delta H^\mu+\nabla p^\mu&=0,
     &H^\mu(0)&=V_q,\\
 (\partial_s+H^\mu\cdot\nabla-\mu\Delta)Z^\mu&=4\mu,
     &Z^\mu(0)&=W .
\end{align*}

\emph{Step 2. The transport at $\mu=0$.} In this case, the vortex $V_q$ is stationary, and the particle that starts at $q+y$ has the position $q+\xi(s)$, where
\[
 \xi'=\chi(|\xi|^2)J\xi,\qquad
 (|\xi|^2)'=2\chi(|\xi|^2)\xi\cdot J\xi=0,\qquad \xi(0)=y .
\]
Thus, $|\xi|$ is constant, and the angular speed equals $\chi(|y|^2)$. Let $R_\theta$
be the rotation by the angle $\theta$. The particle map and the transported axial speed are
\[
 \Phi_s(q+y)=q+R_{s\chi(|y|^2)}y,\qquad
 Z^0(s,\Phi_s(\PhysicalPoint))=W(\PhysicalPoint),\qquad Z^0(s,\PhysicalPoint)=W(\Phi_{-s}(\PhysicalPoint)).
\]
In particular, $Z^0=W$ near $\partial D$.

\emph{Step 3. The viscous error.} Let $e=H^\mu-V_q$ and
$h=Z^\mu-Z^0$. Subtracting the equations for $(V_q,P_q)$ and $Z^0$, we get
\begin{align*}
 (\partial_s+H^\mu\cdot\nabla-\mu\Delta)e+\nabla(p^\mu-P_q)
 &=-(e\cdot\nabla)V_q+\mu\Delta V_q,\\
 (\partial_s+H^\mu\cdot\nabla-\mu\Delta)h
 &=-e\cdot\nabla Z^0+\mu(4+\Delta Z^0).
\end{align*}
Both errors vanish initially and on the wall. Let $M=\|\nabla V_q\|_\infty$. Taking the $L^2$ inner products
with $e$ and $h$ and dividing by the norms of the errors as in Lemma~\ref{rw02:mean}, we get
\begin{align*}
 (\|e\|_2)'&\le M\|e\|_2+\mu\|\Delta V_q\|_2,\\
 (\|h\|_2)'&\le\|\nabla Z^0\|_\infty\|e\|_2
                     +\mu\|4+\Delta Z^0\|_2 .
\end{align*}
Integrating in $s\in[0,\pi]$, we obtain
\begin{align*}
 \|e(s)\|_2&\le \mu\|\Delta V_q\|_2\int_0^s e^{M(s-\sigma)}\,d\sigma,\\
 \|h(s)\|_2&\le\int_0^s\big(\|\nabla Z^0(\sigma)\|_\infty\|e(\sigma)\|_2
                  +\mu\|4+\Delta Z^0(\sigma)\|_2\big)\,d\sigma\le C\mu .
\end{align*}
For the last bound, we set
$\vartheta(y)=-s\chi(|y|^2)$. Since $|R_\vartheta y|=|y|$ and $\partial_j R_{\vartheta}=(\partial_j\vartheta)R_{\vartheta}J$, we have
\begin{align*}
 Z^0(s,q+y)&=1-|q|^2-|y|^2-2q\cdot R_{\vartheta}y,\\
 4+\Delta Z^0(s,q+y)
 &=-2q\cdot R_{\vartheta}\big(2J\nabla\vartheta
                      +Jy\,\Delta\vartheta-y|\nabla\vartheta|^2\big).
\end{align*}
The last expression vanishes both for $|y|<r_*$, where $\vartheta=-s$,
and for $|y|>r^*$, where $\vartheta=0$. On the intervening annulus,
$\|\nabla\vartheta\|_\infty+\|\nabla^2\vartheta\|_\infty\le C_\chi\pi$ for
$0\le s\le\pi$. Therefore, $\|\nabla Z^0\|_\infty+\|4+\Delta Z^0\|_2\le C$ with $C$ independent of $d$ and $\nu$.

\emph{Step 4. The half-turn.} In the core, we have $\chi=1$ and $R_{-\pi}y=-y$ at $s=\pi$, so that
\begin{align*}
 Z^0(\pi,q+y)-W(q+y)
 &=|q+y|^2-|q-y|^2=4q\cdot y,\\
 D_*^2=16\int_{|y|<r_*}(q\cdot y)^2dy
 &=16|q|^2\int_0^{r_*}\rho^3d\rho\int_0^{2\pi}\cos^2\theta\,d\theta
 =4\pi |q|^2 r_*^4 .
\end{align*}
Restricting the norm to the core and using $s=dt$ and $\mu=\nu/d$, we conclude that
\[
 \|u_3(\pi/d)-W\|_{L^2(D)}\ge D_*-\|h(\pi)\|_2\ge D_*-C\nu/d .
\]
This completes the proof of \eqref{engsh:depart}.
\end{proof}

\subsection{Adding an axial oscillation}
We now add a single axial oscillation to the vortex data. Its $H^2$ norm must be comparable to that of
the vortex, while its $H^1$ norm, which controls its effect on the solution up to the half-turn, must be small. For a wave with frequency $k=m\ell_0$ and amplitude $d/(1+k^2)$, the $H^2$ norm is of order $d$ and the $H^1$ norm is of order $d/k$. We also take $\nu k^2\ge4$.
By uniqueness on the interval of strong existence, the resulting solution has the axial period $2\pi/k$, so that
$b=u-U_P$ satisfies
\[
 \|P_{\ne}b\|_2\le k^{-1}\|\partial_z b\|_2 .
\]
The following lemma gives a neighborhood of $U_P$ in which such a solution
decays after the half-turn.

\begin{lemma}[Attraction after a finite time]\label{rw02:attract}
Let $0<\nu\le1$ and $k\in\ell_0\mathbb N$ satisfy $\nu k^2\ge4$.
There is a constant $c_3>0$ independent of $\nu,k$ such that every
solenoidal perturbation $b_0=u(0)-U_P\in H^1_0(\mathcal O)$ of axial
period $2\pi/k$ with $\|b_0\|_{H^1}\le c_3\nu^5$ gives a global strong
solution converging to $U_P$ in $L^2$.
\end{lemma}
\begin{proof}
Let $b=u-U_P$, $v=P_{\ne}b$ and $\bar b=P_0b$. The equation is
\[
 b_t-\nu\Delta b+W\partial_zb+(b_h\cdot\nabla W)e_3
       +(b\cdot\nabla)b+\nabla p=0,\qquad \operatorname{div}b=0 .
\]
The bound \eqref{engsh:upper} for axially independent solutions and the example in Lemma~\ref{rw02:viscous} show that the response to $-\bar b_h\cdot\nabla W$ can be of order $\nu^{-1}$ times the initial size of the crossflow. For this reason, we use the weight
$a=c_0\nu$ for $\bar b_3$, where $0<c_0<1$ is fixed below, and set
\[
 E=\|(v,\bar b_h,a\bar b_3)\|_2^2,\qquad
 D_0=\|(\nabla v,\nabla\bar b_h,a\nabla\bar b_3)\|_2^2,\qquad y=\|\nabla b\|_2^2 .
\]

\emph{Step 1. The weighted energy.} We extend the mean fields constantly in $z$ and take all inner products on the pipe.
By orthogonality and the Dirichlet Poincar\'e inequality, we have
\[
 a^2\|b\|_2^2\le E\le\|b\|_2^2,\qquad
 a^2 y\le D_0\le y,\qquad \lambda_D E\le D_0 .
\]
We take the $L^2$ inner product of the equation for $b$ with
$T_ab=b-(1-a^2)\bar b_3e_3$. Since $T_ab$ is solenoidal, vanishes at the wall and differs from $b$ by a field independent of $z$, we have
\[
 (\nabla p,T_ab)=(W\partial_z b,T_ab)=0,\qquad
 (\partial_tb,T_ab)=\tfrac12E',\qquad (-\nu\Delta b,T_ab)=\nu D_0 .
\]
By the orthogonality of $P_0$ and $P_{\ne}$ and $(b\cdot\nabla b,b)=0$, we get
\begin{align*}
 \tfrac12 E'+\nu D_0
 &=-(v_h\cdot\nabla W,v_3)-a^2(\bar b_h\cdot\nabla W,\bar b_3)
        +(1-a^2)(b\cdot\nabla b_3,\bar b_3).
\end{align*}
By the Poincar\'e inequalities in $z$ for $v$ and on the disk for the mean and by the Sobolev inequality, we have
\begin{align*}
 |(v_h\cdot\nabla W,v_3)|&\le 2\|v_h\|_2\|v_3\|_2
      \le\|v\|_2^2\le k^{-2}\|\nabla v\|_2^2,\\
 a^2|(\bar b_h\cdot\nabla W,\bar b_3)|
 &\le C a\|\nabla\bar b_h\|_2\|a\nabla\bar b_3\|_2\le C aD_0,\\
 |(b\cdot\nabla b_3,\bar b_3)|
 &\le \|b\|_6\|\nabla b\|_2\|\bar b_3\|_3
 \le C y^{3/2}\le C a^{-2}\sqrt y\,D_0 .
\end{align*}
Since $a=c_0\nu$, we take first $c_0$ and then $c_2$ small enough so that
$Cc_0\le1/8$ and $Cc_2/c_0^2\le1/8$. If
$\sqrt y\le c_2\nu^3$, then by $\nu k^2\ge4$, we have
\[
 k^{-2}+Ca+Ca^{-2}\sqrt y
 \le \nu/4+\nu/8+\nu/8=\nu/2 .
\]
Therefore, $\tfrac12E'+\nu D_0\le\tfrac\nu2D_0$, that is, $E'+\nu D_0\le0$. Integrating in time and using $a^2y\le D_0$, we obtain
\[
 E(t)+\nu\int_0^t D_0\,ds\le E(0),\qquad
 \int_0^t y\,ds\le(\nu a^2)^{-1}E(0).
\]

\emph{Step 2. The gradient estimate.} Next, we take the $L^2$ inner product with $Ab$, where $A=A_{\mathcal O}$ is the Stokes operator on the pipe. We have
$\|W\partial_z b+(b_h\cdot\nabla W)e_3\|_2\lesssim\sqrt y$, and,
by interpolation and Stokes regularity,
\begin{align*}
 |(b\cdot\nabla b,Ab)|
 &\le\|b\|_6\|\nabla b\|_2^{1/2}\|\nabla b\|_6^{1/2}\|Ab\|_2
 \le C y^{3/4}\|Ab\|_2^{3/2}\\
 &\le\tfrac{\nu}{4}\|Ab\|_2^2+C\nu^{-3}y^3 .
\end{align*}
If $y\le c_2^2\nu^6$, then $\nu^{-3}y^3\le c_2^4\nu^{10}(\nu^{-1}y)$.
Together with the bound for $\int_0^ty\,ds$, this gives
\begin{align*}
 y'+\nu\|Ab\|_2^2&\le C\nu^{-1}y+C\nu^{-3}y^3\le C'\nu^{-1}y,\\
 \sup_{s\le t}y(s)&\le y(0)+C'\nu^{-1}\int_0^t y(s)\,ds\\
 &\le y(0)+C'(\nu^2a^2)^{-1}E(0)\le C''\nu^{-4}y(0),
\end{align*}
where we used $E(0)\le\lambda_D^{-1}y(0)$ and $a=c_0\nu$.

\emph{Step 3. Conclusion.} We take $c_3$ such that $\sqrt{C''}c_3<c_2/2$. If $y(0)^{1/2}\le c_3\nu^5$, then
$\sup_{s\le t}y(s)^{1/2}\le c_2\nu^3/2$. By continuity, $y^{1/2}\le c_2\nu^3$ holds for all times, and the solution is global by Lemma~\ref{engaux:local}. Since $E'+\nu D_0\le0$, $D_0\ge\lambda_D E$ and $a^2\|b\|_2^2\le E$, we conclude that
\[
 \|b(t)\|_2\le a^{-1}E(0)^{1/2}e^{-\lambda_D\nu t/2}
 \longrightarrow 0\qquad(t\to\infty,\ \nu\text{ fixed}).
\]
\end{proof}

\begin{lemma}[Finite-time comparison in $H^1$]\label{node:finitecompare}
Let $U$ be a real strong solution of \eqref{eng:NS} on $[0,T]$ with
$U\in L^\infty(0,T;H^1)\cap L^2(0,T;H^2)$, and set
\[
 L(s)=C\nu^{-1}\bigl(\|U(s)\|_\infty^2+\|\nabla U(s)\|_3^2\bigr)
      +C\nu^{-3},\qquad K=\int_0^T L(s)\,ds .
\]
Here $C$ is a sufficiently large constant depending only on the pipe. For a solenoidal $b_0\in H^1_0$, let $u$ solve the same equation with $u(0)=U(0)+b_0$. If
$e^{K/2}\|\nabla b_0\|_2\le1/2$, then $u$ exists on $[0,T]$ and
$\sup_{s\le T}\|u(s)-U(s)\|_{H^1}\le C_D e^{K/2}\|\nabla b_0\|_2$.
\end{lemma}
\begin{proof}
Let $b=u-U$, $A=A_{\mathcal O}$ and $y=\|\nabla b\|_2^2$. Subtracting the equations for $u$ and $U$
and taking the $L^2$ inner product with $Ab$, we get
\[
 \tfrac12y'+\nu\|Ab\|_2^2
 =-((U\cdot\nabla)b,Ab)-((b\cdot\nabla)U,Ab)-((b\cdot\nabla)b,Ab).
\]
By the Sobolev and Stokes inequalities, we have
\begin{align*}
 \|(U\cdot\nabla)b\|_2+\|(b\cdot\nabla)U\|_2
 &\le (\|U\|_\infty+C\|\nabla U\|_3)\sqrt y,\\
 |((b\cdot\nabla)b,Ab)|
 &\le C y^{3/4}\|Ab\|_2^{3/2}
 \le\tfrac{\nu}{4}\|Ab\|_2^2+C\nu^{-3}y^3 .
\end{align*}
By the embedding $H^2\hookrightarrow L^\infty\cap W^{1,3}$, we have
\[
 K\le C\nu^{-1}\int_0^T\|U(s)\|_{H^2}^2\,ds+C\nu^{-3}T<\infty .
\]
If $y\le1$, then $y^3\le y$. Let $J(t)=\int_0^t L(s)\,ds$. By Young's inequality for the two
terms containing $U$, we obtain
\begin{align*}
 (e^{-J}y)' +\nu e^{-J}\|Ab\|_2^2 &\le 0,\\
 e^{-J(t)}y(t)+\nu\int_0^t e^{-J(s)}\|Ab(s)\|_2^2\,ds &\le y(0).
\end{align*}
Let $T_u$ be the maximal existence time of $u$. On $[0,T]\cap[0,T_u)$, the bound $e^{K}\|\nabla b_0\|_2^2\le1/4$ gives $y(t)\le e^Ky(0)\le1/4$ until the first time $y=1$. By continuity no such time exists. If $T_u\le T$, then
$\sup_{t<T_u}\|u(t)\|_{H^1}\le \sup_{t\le T}\|U(t)\|_{H^1}+ C_D/2$,
contradicting Lemma~\ref{engaux:local}. Thus $T_u>T$, and the claimed bound follows
from $\|b(t)\|_{H^1}\le C_D\sqrt{y(t)}$.
\end{proof}

\begin{lemma}[Persistence under high axial oscillations]\label{rw02:persist}
Fix $0<\nu,d\le1$ with $C\nu/d\le D_*/4$ in~\eqref{engsh:depart}.
There exists a smooth solenoidal perturbation $d\,d_k$ with zero axial mean and $\|d_k\|_{H^2}\asymp1$ such that the solution with initial data $(dV_q,W)+d\,d_k$ is global and satisfies
$\|u(\pi/d)-U_P\|_2\ge c_D' D_*$, where $c_D'>0$ depends only on the period.
\end{lemma}
\begin{proof}
Let $U$ be the $z$-independent solution with initial data $(dV_q,W)$, and let $T_0=\pi/d$.

\emph{Step 1. The oscillation.} We fix a nonzero
real stream function $\psi\in C_c^\infty(D)$ and set
\[
 b_\psi=(\partial_2\psi,-\partial_1\psi),\qquad
 d_k(\PhysicalPoint,z)=\frac{(b_\psi(\PhysicalPoint),0)\cos(kz)}{1+k^2},
 \qquad k\in\ell_0\mathbb N .
\]
Since $\operatorname{div}_{\PhysicalPoint} b_\psi=0$, the field $d_k$ is solenoidal and has zero trace
and zero axial mean. For every $k\ge1$, we have
\begin{align*}
 \|d_k\|_{H^2(\mathcal O)}
 &\ge \|\partial_z^2d_k\|_2
  = (L_z/2)^{1/2}\frac{k^2}{1+k^2}\|b_\psi\|_{L^2(D)}
  \ge \tfrac12(L_z/2)^{1/2}\|b_\psi\|_{L^2(D)},\\
 \|d_k\|_{H^j(\mathcal O)}
 &\le C_{\psi,L_z}\frac{k^j}{1+k^2}\qquad(j=0,1,2).
\end{align*}
In particular,
\[
 \|d\,d_k\|_{H^2}\asymp d,\qquad
 \|d\,d_k\|_{H^1}\le C_{\psi,L_z}\frac{d}{k},\qquad
 \|d\,d_k\|_2\le C_{\psi,L_z}\frac{d}{k^2}.
\]

\emph{Step 2. The choice of $k$.} We keep $\nu$ and $d$ fixed. Since $U-U_P\in L^2(0,\infty;H^2)$ by Lemma~\ref{rw02:mean}, we have
\[
 \lim_{S\to\infty}\int_S^{S+1}\|U(t)-U_P\|_{H^1(\mathcal O)}^2\,dt=0 .
\]
We choose $S>T_0$ such that this integral is at most $(c_3\nu^5/4)^2$. Then there is a $T\in[S,S+1]$ with
\[
 \|U(T)-U_P\|_{H^1}\le c_3\nu^5/4 .
\]
For the fixed $\nu,d$, both $T$ and the integral $K$ of
Lemma~\ref{node:finitecompare} are independent of $k$. Choose $C_1$ so that $\|\nabla d_k\|_2\le C_1/k$ for $k\ge1$, and put
\[
 \epsilon_\nu=\min\{1/2,\ L_z^{1/2}D_*/4,\ c_3\nu^5/4\},\qquad
 C_2=\max(1,C_D)C_1 .
\]
It suffices to choose any integer $m$ with
\[
 k=m\ell_0\ge\max\{2/\sqrt\nu,\ C_2e^{K/2}d/\epsilon_\nu\}.
\]
Then $\nu k^2\ge4$ and for $b_0=d\,d_k$ we have
$\max(1,C_D)e^{K/2}\|\nabla b_0\|_2\le\epsilon_\nu$.

\emph{Step 3. Conclusion.} By Lemma~\ref{node:finitecompare}, the solution $u$ exists on $[0,T]$, and
$b=u-U$ satisfies $\sup_{t\le T}\|b(t)\|_{H^1}\le\epsilon_\nu$.
At the times $T_0$ and $T$, we get
\begin{align*}
 \|u(T_0)-U_P\|_2
 &\ge L_z^{1/2}(D_*-C\nu/d)-\|b(T_0)\|_2
 \ge L_z^{1/2}D_*/2,\\
 \|u(T)-U_P\|_{H^1}
 &\le\|U(T)-U_P\|_{H^1}+\|b(T)\|_{H^1}
 \le c_3\nu^5/2 .
\end{align*}
By uniqueness, the solution has the axial period $2\pi/k$. By Lemma~\ref{rw02:attract}, applied from the time $T>T_0$, it is
global and converges to $U_P$.
\end{proof}

\begin{proof}[Proof of Theorem~\ref{eng:lower}]
Fix $0<\beta<\gamma<1$, and let $d=\nu^\gamma$ and $T_0=\pi/d$. We have
\[
 \frac{d}{\nu^\beta}=\nu^{\gamma-\beta}\longrightarrow0,\qquad
 \frac{\nu}{d}=\nu^{1-\gamma}\longrightarrow0 .
\]
For sufficiently small $\nu$, the second limit gives $C\nu/d\le D_*/4$.
In the axially independent example, by Lemma~\ref{rw02:turn}, we get
\[
 \|u^\nu(T_0)-U_P\|_2\ge L_z^{1/2}(D_*-C\nu/d)\ge\tfrac34L_z^{1/2}D_* .
\]
In the oscillatory example, Lemma~\ref{rw02:persist} gives $k=k(\nu)$ and
\begin{align*}
 P_0 h_0^\nu&=(dV_q,0), &P_{\ne}h_0^\nu&=d\,d_{k(\nu)},\\
 \delta_a&=d\|V_q\|_{H^2(\mathcal O)}, &\delta_n&\asymp d .
\end{align*}
Since $\nu k(\nu)^2\ge4$, the fraction of the initial kinetic energy in the nonzero modes satisfies
\[
 \frac{\|P_{\ne} h_0^\nu\|_2^2}{\|h_0^\nu\|_2^2}
 =\frac{\|d_{k(\nu)}\|_{L^2(\mathcal O)}^2}
 {L_z\|V_q\|_{L^2(D)}^2+\|d_{k(\nu)}\|_{L^2(\mathcal O)}^2}
 \lesssim (1+k(\nu)^2)^{-2}\lesssim\nu^2 .
\]
In both cases,
\[
 \liminf_{\nu\downarrow0}\|u^\nu(T_0)-U_P\|_2\ge\tfrac12L_z^{1/2}D_* ,
\]
and in the oscillatory example $\delta_a\asymp\delta_n\asymp d=\nu^\gamma$. By the first limit, both families have the size $o(\nu^\beta)$ in $H^2$. At the endpoint exponent $\beta=1$, by \eqref{eng:physall} and
$\delta_a+\delta_n\lesssim\delta$, we have
\[
 \sup_{t\ge0}\|u^\nu(t)-U_P\|_2
 \le C\big(\delta+\delta/\nu+(\delta/\nu)^2\big)\longrightarrow0
 \qquad\text{if }\delta=o(\nu).
\]
This completes the proof of the theorem.
\end{proof}

\Needspace{23\baselineskip}
\paragraph{Comparison with a transported profile.}
The examples above measure the departure from $U_P$. To separate the effect of transport, let $\bar u=P_0u$, $v=P_{\ne}u$, and write
\[
 \mathscr D=\partial_t+\bar u_h\cdot\nabla_{\PhysicalPoint}-\nu\Delta_{\PhysicalPoint}.
\]
Let $M$ solve $\mathscr D M=4\nu$ with $M(0)=W$ and $M|_{\partial D}=0$.
For a smooth solution, axial averaging gives
\begin{align*}
 P_0[(u\cdot\nabla)u_3]
 &=\operatorname{div}_{\PhysicalPoint}P_0(u_hu_3)\\
 &=\bar u_h\cdot\nabla_{\PhysicalPoint}\bar u_3
     +\operatorname{div}_{\PhysicalPoint}P_0(v_hv_3).
\end{align*}
Here $P_0\partial_z=0$ and $\operatorname{div}_{\PhysicalPoint}\bar u_h=0$. Set $h=\bar u_3-M$. Since $h$ vanishes at the wall,
\begin{align*}
 \mathscr D h&=-\operatorname{div}_{\PhysicalPoint}P_0(v_hv_3),\\
 \tfrac12\partial_t\|h\|_2^2+\nu\|\nabla_{\PhysicalPoint}h\|_2^2
 &=(P_0(v_hv_3),\nabla_{\PhysicalPoint}h)\\
 &\le\tfrac{\nu}{2}\|\nabla_{\PhysicalPoint}h\|_2^2+(2\nu)^{-1}\|P_0(v_hv_3)\|_2^2 .
\end{align*}
For the axially independent vortex data of Lemma~\ref{rw02:turn}, $v=0$ and $h(0)=0$. Thus $\bar u_3=M$ and
\[
 \|u(t)-M(t)e_3\|_{L^2(\mathcal O)}
 =L_z^{1/2}\|\bar u_h(t)\|_{L^2(D)}
 \le L_z^{1/2}d\,\|V_q\|_{L^2(D)} .
\]
At $t=\pi/d$ this distance tends to zero whereas the distance to $U_P$ stays bounded below.

For comparison, write the inverse map as $\InverseCoordinateMap(t,\PhysicalPoint)$ and the amplitude in physical time as $a(t)$. Since $W(y)=1-|y|^2$, the chain rule gives
\begin{align*}
 \mathscr D |\InverseCoordinateMap|^2&=2\InverseCoordinateMap\cdot\mathscr D \InverseCoordinateMap-2\nu|\nabla_{\PhysicalPoint}\InverseCoordinateMap|_{\mathrm F}^2,\\
 \mathscr D (aW(\InverseCoordinateMap))&=a'W(\InverseCoordinateMap)-2a\InverseCoordinateMap\cdot\mathscr D \InverseCoordinateMap
                    +2\nu a|\nabla_{\PhysicalPoint}\InverseCoordinateMap|_{\mathrm F}^2 .
\end{align*}
On any interval on which the coordinates of
Section~\ref{engnl:section} exist, $A\bar u_h^\sharp=Jv$ in the notation
of that section. Hence
\begin{align*}
 (\mathscr D\InverseCoordinateMap)^\sharp&=c-\nu d_*+Jv=a\gamma,\qquad
 (|\nabla_{\PhysicalPoint}\InverseCoordinateMap|_{\mathrm F}^2)^\sharp
 =\operatorname{tr}G=g,\\
 \big(\mathscr D(aW(\InverseCoordinateMap))\big)^\sharp
 &=a a_\tau W-2a^2\PlanePoint\cdot\gamma+2\nu a g\\
 &=a(4\nu/a-2\nu g(0))(1-r^2)+2\nu a g\\
 &\quad-2\nu a\big[g-g(0)+(g(0)-2/a)r^2\big]=4\nu
\end{align*}
by \eqref{engnl:gauge}. At $t=0$ the map is the identity and $a=1$.
At the wall the map fixes every point. The difference
$B=aW(\InverseCoordinateMap)-M$ thus has zero initial and boundary data,
and $\frac12\partial_t\|B\|_2^2+\nu\|\nabla_{\PhysicalPoint} B\|_2^2=0$.
Consequently $aW(\InverseCoordinateMap)=M$ throughout that interval.

\clearpage
\appendix
\phantomsection\addcontentsline{toc}{part}{Appendices}
\section{Fredholm realization of the scalar boundary problems}\label{seriesI:fredholm}

We first include the regularity condition at the axis in the function space. For \(N=|n|\ge1\), let
\(u=r^N v\) in the operator \(T\). Then
\[
 -r^{-N}T(r^Nv)=P v,\qquad
 P=-\rho^{-1}\operatorname{div}(\rho\nabla)+
         L^2+\frac{2NL^2}{N^2+L^2r^2},
 \quad \rho=(N^2+L^2r^2)^{-1},
\]
for radial functions on the unit ball in dimension \(2N+2\). Indeed,
\(\Delta_{N,l}(r^Nv)=r^N\big(v''+(2N+1)r^{-1}v'-L^2v\big)\), the radial Laplacian in dimension \(2N+2\) is
\(\partial_r^2+(2N+1)r^{-1}\partial_r\), and \(\rho'/\rho=-2L^2r/(N^2+L^2r^2)\). In the
axisymmetric case, we use the regular meridional potential
\(\psi=r v\) and \(B=\Delta_{1,l}\), for which
\(-r^{-1}B(rv)=(-\Delta_4+L^2)v\). For each fixed mode, \(\rho\) and the potential
are smooth up to the center. The norm is that of
\(L^2_{\rm rad}(\rho\,dx)\), with \(\rho=1\) in the
axisymmetric case. In this appendix, we only consider the
Fredholm index for a fixed mode. The uniform constants are
obtained from the regional estimates.

In both cases put \(d=2N+2\), with \(N=1\) for the axisymmetric potential.
The change \(u=r^Nv\) identifies the modal \(L^2(\rho r\,dr)\) norm with
the radial \(L^2(\rho r^{d-1}\,dr)\) norm. For zero wall values,
\[
 \int_0^1 (|u'|^2+N^2|u/r|^2)r\,dr
 =\int_0^1 |v'|^2r^{d-1}\,dr .
\]
Indeed, the difference of the integrands is \(N(r^{2N}|v|^2)'\).
The identity extends by density from smooth regular modes. Thus the
Dirichlet energy spaces and their duals are identified as well, with
equivalent norms at fixed mode. Clamping \(u\) amounts to clamping \(v\).

For example, let $g=g_1'+g_2$ with $(g_1,g_2/k)\in L_s^2$, $0\le s<1$, and test the lifted source against a smooth radial function $h$ vanishing on the boundary. For $z=r^Nh$, suppressing the surface area of the unit sphere, we have
\[
 \langle r^{-N}g,h\rangle_\rho
 =\int_0^1\left[g_2\,\rho r\bar z-g_1(\rho r\bar z)'\right]\,dr .
\]
Since $|(\rho r)'|\le\rho$ and $k\lesssim_{N,L} r^{-1}$, the modulus is bounded by
\[
 C_{N,L}\|(g_1,g_2/k)\|_s
 \big(\|z'\|_0+\|z/r\|_0\big)
 \le C_{N,L}\|(g_1,g_2/k)\|_s\,\|h\|_{H^1_0(B_d)} .
\]
Here $\|u\|_0\le\|u\|_s$. The identity extends by density and does not prescribe a trace for $g_1$.
For the meridional exponent $a=s-1<0$ in Section~\ref{engax:sec}, we use the
Fredholm argument only for smooth data. For instance, the estimate used to
pass to the limit in the axial force is
\[
 |\langle-lH',z\rangle_a|
 \le L\|H\|_a\big(\|z'\|_a+|1-2a|\|z/r\|_a\big),
 \qquad L\|H\|_a=L\|rH\|_s .
\]
This pairing uses the measure $r^{1-2a}dr$ of Lemma~\ref{rw14:reduction}.
It does not require $H'$ to belong to the unweighted lifted dual.

\begin{lemma}[The clamped fourth-order graph]\label{seriesI:clamped-domain}
Let \(P=-\rho^{-1}\operatorname{div}(\rho\nabla)+V_0\) have smooth
real radial coefficients and \(\rho>0\) on the closed unit ball. On
\[
 \mathcal D_{\rm c}=H^4_{\rm rad}\cap H_0^2,\qquad
 \mathcal H=L^2_{\rm rad}(\rho\,dx),
\]
the operator \(P^2+\mathcal R:\mathcal D_{\rm c}\to\mathcal H\) has
Fredholm index zero for every compact linear map
\(\mathcal R:\mathcal D_{\rm c}\to\mathcal H\).
The same assertion holds for the pair
\[
 \mathcal D_{\rm c}^{-}=H^3_{\rm rad}\cap H_0^2,\qquad
 \mathcal H^{-}=(H^1_{0,\rm rad})',
\]
with duality taken relative to $\rho\,dx$.
\end{lemma}
\begin{proof}
Let \(c>0\) be such that \(Q=P+c\) is positive with the Dirichlet boundary
condition. For given \(f\), let \(Qw_D=f\) and \(Qv_D=w_D\) with zero
Dirichlet data, and let \(Qh=0\) with \(h(1)=1\) and
\(Qv_b=h\) with \(v_b(1)=0\), where the equations are solved
weakly on the whole ball, including its center. Let \(d\) be the dimension of the ball and \(p(r)=r^{d-1}\rho(r)\). Since \(Q\) is formally symmetric on \(\mathcal H\), by Green's formula, we have
\[
 \int_0^1\big((Qv_b)\bar h-v_b\,\overline{Qh}\big)p\,dr
 =-p(1)\big(v_b'(1)\bar h(1)-v_b(1)\bar h'(1)\big).
\]
By \(Qv_b=h\), \(Qh=0\), \(h(1)=1\) and \(v_b(1)=0\), we get
\[
            -p(1)v_b'(1)=\int_0^1|h|^2p\,dr>0 .
\]
In particular, \(v_b'(1)\ne0\). Since \(Q^2v_b=Qh=0\), the function \(v=v_D-v_D'(1)v_b/v_b'(1)\) satisfies \(Q^2v=f\) and
\(v(1)=v'(1)=0\). Its \(H^4\) regularity follows from the two second-order
Dirichlet problems. On
\(\mathcal D_{\rm c}\), the boundary terms in Green's formula vanish, so that
\((Q^2v,v)_{\mathcal H}=\|Qv\|_{\mathcal H}^2\). Therefore, \(Q^2v=0\) implies \(Qv=0\) and \(v=0\), and the inverse of \(Q^2\)
is bounded from \(\mathcal H\) onto \(\mathcal D_{\rm c}\). By the compact Sobolev embedding,
\(P^2-Q^2=-2cP-c^2\) is compact from this domain into
\(\mathcal H\). Write \(C_{\rm c}v=Q^2v\) on \(\mathcal D_{\rm c}\).
Its inverse includes the slope correction above. Since
\[
P^2+\mathcal R=C_{\rm c}\big(I+C_{\rm c}^{-1}(P^2-Q^2+\mathcal R)\big) ,
\]
where \(C_{\rm c}^{-1}(P^2-Q^2+\mathcal R)\) is compact on \(\mathcal D_{\rm c}\), the operator has index zero.

For $f\in\mathcal H^{-}$ the two Dirichlet estimates and the trace theorem give
\[
 \|w_D\|_{H^1}+\|v_D\|_{H^3}+|v_D'(1)|
 \lesssim_{P,c,d}\|f\|_{\mathcal H^{-}} .
\]
The same slope correction gives $v\in\mathcal D_{\rm c}^{-}$.
By approximation in $H^2_0$, $\langle Q^2v,v\rangle_\rho=\|Qv\|_{\mathcal H}^2$,
and $P^2-Q^2$ maps $H^3$ boundedly into $H^1$, compactly into $\mathcal H^{-}$.
This proves the second assertion.
\end{proof}

For the auxiliary conditions $v(1)=Pv(1)=0$ use
$\{v\in H^3_{\rm rad}:v(1)=Pv(1)=0\}$ in place of $\mathcal D_{\rm c}^{-}$.
Since $v(1)=0$, the second trace equals $Qv(1)$. Thus $v_D$ already
satisfies both conditions. Two successive Dirichlet inversions give the
isomorphism for $Q^2$, and the same compact perturbation argument applies.

\paragraph{The mixed viscous operator.}
For \(n=N\ge1\), the product \(T\mathcal H_n\) in
Sections~\ref{engin:section} and~\ref{engvp:section} requires a separate
argument because the two factors have different radial drifts at zero.
We give it on the unit ball, the general finite radius following by scaling.
Write \(B_j\) for the unit ball in dimension \(j\), and set
\begin{align*}
 \phi&=r^N v,\qquad b=r^{-N}\mathcal H_n\phi=(\Delta_{d-2}-L^2)v,\\
 w&=r^{-N}T\phi=-Pv
 =b+\frac{2N^2}{N^2+L^2r^2}\frac{v'}r
      -\frac{2NL^2}{N^2+L^2r^2}v .
\end{align*}
Here \(\Delta_j\) denotes the radial Laplacian in dimension \(j\).
For \(F\in H^{-1}_{\rm rad}(B_d)\), solve \(Pb=F\) with \(b(1)=a\),
then solve \((\Delta_{d-2}-L^2)v=b\) with \(v(1)=0\).
Both are coercive Dirichlet problems after a lift and the appropriate
choice of sign. The change of dimension is justified by
\[
 \|b\|_{L^2(B_{d-2})}\lesssim_d
 \|b/r\|_{L^2(B_d)}\lesssim_d\|b\|_{H^1(B_d)}
\]
by Hardy's inequality with a cutoff at the center, since \(d\ge4\).
Thus \(\|v\|_{H^2(B_{d-2})}\lesssim\|F\|_{H^{-1}(B_d)}+|a|\).
Also \(w\in H^1(B_d)\) with the same bound, since
\((v'/r)'=(v''-v'/r)/r\) and both \(v''\) and \(v'/r\) are
controlled by the Hessian in dimension \(d-2\).

For \(F=0,\ a=1\), the maximum principle gives \(b>0\), and
\(v'(1)>0\) by the boundary point lemma. Hence also
\(w(1)=1+2N^2v'(1)/(N^2+L^2)>0\).
Either \(v'(1)=0\) or \(w(1)=0\) therefore determines \(a\) uniquely
and boundedly for each \(F\). On the graph parametrized by
\(b\in H^1_{\rm rad}(B_d)\) with this homogeneous wall constraint,
\(-r^{-N}T\mathcal H_n\phi=Pb\) is an isomorphism onto
\(H^{-1}_{\rm rad}(B_d)\). The terms with bounded smooth coefficients
multiplying \(w,v\) are compact into this dual by the compact embedding
of \(H^1(B_d)\) into \(L^2(B_d)\). This gives index zero for the mixed
problems, including the auxiliary boundary condition.

For smooth lifted sources the kernel and the solutions are regular at
the center. Indeed, for every integer \(j\ge1\) the same Hardy estimate
on Cartesian derivatives gives \(H^j_{\rm rad}(B_d)\subset
H^{j-1}_{\rm rad}(B_{d-2})\) under identification of radial profiles.
Conversely, \(H^j_{\rm rad}(B_{d-2})\subset H^j_{\rm rad}(B_d)\).
To see the latter bound, at \(r e_1\) for \(r>0\) take a finite Taylor
expansion in the squared transverse distance. Each derivative with
transverse indices of total order \(2k\) is zero or a fixed multiple
of the derivative with all \(2k\) indices equal to \(2\), and odd
transverse orders vanish. Integrate with \(r^{d-1}\le r^{d-3}\)
and use radial smooth approximation. Thus if \(Pb\in H^j(B_d)\),
Dirichlet regularity gives \(b\in H^{j+2}(B_d)\), then
\(v\in H^{j+3}(B_{d-2})\) and \(w=-Pv\in H^{j+1}(B_d)\).
Iteration starting at \(j=0\) proves the assertion.

In the wall corrections above, the additional boundary trace of the
auxiliary Dirichlet problem is removed by means of the homogeneous solution, as in this proof. For the coupled velocity
problem, we use instead the Stokes operator on the fixed domain, which
includes the pressure and the divergence condition.

\section[The Airy integral at the wall]{The Airy integral at the wall}\label{engairy:section}
The limiting wall profile in Lemma~\ref{rw11:limit} satisfies
$V''=(m+i(b+cy))V$ on $y>0$, where $m\ge0$ and $b$ is real.
For $c>0$, let
$d=c^{1/3}$, $z=(b-im)/d^2$ and $\alpha=e^{i\pi/6}$. By
$\operatorname{Ai}''(w)=w\operatorname{Ai}(w)$, we have
\[
 \frac{d^2}{dy^2}\operatorname{Ai}(\alpha(z+dy))
   =\alpha^3d^2(z+dy)\operatorname{Ai}(\alpha(z+dy))
   =(m+i(b+cy))\operatorname{Ai}(\alpha(z+dy)),
\]
since $\alpha^3=i$. Here $\Im z=-m/d^2\le0$, so that the integral over $y>0$
leads to horizontal translates of the Airy primitive in
the lower half-plane. The same rotation is used in the wall problems for the Couette and the
pipe flow~\cite{Romanov,CWZpipe}.

\begin{proposition}[Logarithmic derivative and horizontal decay]\label{rw25:airy}
Let $\alpha=e^{i\pi/6}$ and
$P(z)=\int_0^\infty \operatorname{Ai}(\alpha(z+t))\,dt$.
There is a constant $\kappa>0$ such that, for $\Im z\le0$ and $y\ge0$,
\[
 P(z)P'(z)\ne0,\qquad
 -\Re\frac{P'(z)}{P(z)}\ge\kappa(1+|z|^{1/2}),\qquad
 |P(z+y)|\le e^{-\kappa y}|P(z)|.
\]
\end{proposition}
We first prove that the quotient $g=P/P'$ is analytic on the closed lower
half-plane. Outside the disk of radius
$16$, we use a saddle point estimate, and on the real diameter of this disk, Taylor expansions with rational
interval arithmetic. The estimate inside the disk then follows from the
maximum modulus principle. The
horizontal decay gives the bound for the wall moment in Corollary~\ref{node:airy-laplace}.

\subsection{Contour representation and zeros}
Let
\[
 A(w)=\frac{1}{2\pi i}\int_{h-i\infty}^{h+i\infty}e^{t^3/3-wt}\,dt,
 \quad B(w)=\frac{1}{2\pi i}\int_{h-i\infty}^{h+i\infty}e^{t^3/3-wt}\frac{dt}{t},\quad h>0.
\]
On the line $t=h+iy$, we have
\[
 \Re(t^3/3-wt)=h^3/3-hy^2-h\Re w+y\Im w .
\]
For $0<h_1\le h\le h_2$ and $w$ in a compact set, this is at most
$C-h_1y^2/2$. Therefore, the integrals over the horizontal sides of a rectangle vanish as its height tends to infinity. Moving the contour and differentiating under the integral, we get
\[
 A''(w)-wA(w)=\frac{1}{2\pi i}\int_{h-i\infty}^{h+i\infty}
                \partial_t e^{t^3/3-wt}\,dt=0,\qquad B'(w)=-A(w).
\]
Therefore, both functions are entire in $w$ and independent of $h>0$. With this normalization of the contour integral, $A=\operatorname{Ai}$.

\begin{lemma}[Two error bounds at the Airy saddle]\label{detailD:gauss}
Let $w=q^2$ with $\Re q>0$, $m_q=\Re q/|q|$ and
$I_0=\sqrt{\pi}/\sqrt q$, with $\Re\sqrt q>0$.
For $I=2\pi e^{2q^3/3}A(w)$ and $J=2\pi e^{2q^3/3}qB(w)$, we have
\[
 \frac{|I-I_0|}{|I_0|}\le\frac{15m_q^{-7/2}}{144|q|^3},\qquad
 \frac{|J-I|}{|I_0|}\le\frac{3m_q^{-5/2}}{4|q|^3}.
\]
For fixed $z_0$, the functions $A(\alpha(z_0+t))$ and $B(\alpha(z_0+t))$
decay exponentially as $t\to+\infty$.
\end{lemma}
\begin{proof}
\emph{Step 1. The integrals $I$ and $J$.} We move the contour through the stationary point $q$. On $q+it$, we have
\[
 (q+it)^3/3-q^2(q+it)=-2q^3/3-qt^2-it^3/3 .
\]
Taking the factor $e^{-2q^3/3}/(2\pi)$ out of $A$ and $qB$, we get
\[
 I=\int_{\mathbb R}e^{-qt^2-it^3/3}\,dt,\qquad
 J=\int_{\mathbb R}\frac{q}{q+it}e^{-qt^2-it^3/3}\,dt .
\]
Here $\int_{\mathbb R}e^{-qt^2}\,dt=I_0$ holds
for real $q>0$ and, by analyticity, for $\Re q>0$.

\emph{Step 2. The errors.} In $I$, the sine term vanishes since it is odd. By $|1-\cos(t^3/3)|\le t^6/18$, we get
\[|I-I_0|/|I_0|\le(15/144)m_q^{-7/2}|q|^{-3},\]
where we used $\int_\mathbb R t^6e^{-a t^2}\,dt=15\sqrt\pi/(8a^{7/2})$ for $a>0$.
For $J-I$, we write $q/(q+it)=1-it/q-t^2/[q(q+it)]$. Since the integral of $it e^{-qt^2}$ vanishes, we can replace $e^{-it^3/3}$ by $e^{-it^3/3}-1$ in the linear term. In the quadratic term, we use $|q+it|\ge\Re q$. With $a_q=\Re q>0$, we obtain
\begin{align*}
 |J-I|
 &\le |q|^{-1}\int_{\mathbb R}|t|\,|e^{-it^3/3}-1|e^{-a_qt^2}\,dt
   +(|q|a_q)^{-1}\int_{\mathbb R}t^2 e^{-a_qt^2}\,dt\\
 &\le \frac{3\sqrt\pi}{12|q|a_q^{5/2}}
       +\frac{\sqrt\pi}{2|q|a_q^{5/2}},\\
 \frac{|J-I|}{|I_0|}
 &\le \tfrac34 m_q^{-5/2}|q|^{-3}.
\end{align*}

\emph{Step 3. The decay.} Taking absolute values in the integrals, we have
\[
 |I|\le\sqrt{\pi/a_q},\qquad
 |J|\le m_q^{-1}\!\int_{\mathbb R} e^{-a_q t^2}\,dt
       =m_q^{-1}\sqrt{\pi/a_q}.
\]
Along $w=\alpha(z_0+t)$, the argument of $q$ tends to $\pi/12$, and therefore
$m_q\to\cos(\pi/12)>0$. The common factor
$|e^{-2q^3/3}|$ in $A$ and $qB$ is bounded by $e^{-ct^{3/2}}$ for large $t$, which gives the exponential decay.
\end{proof}

Integrating $B'=-A$ along the ray and using Lemma~\ref{detailD:gauss} at the upper endpoint, we have
\[
 \int_0^R A(\alpha(z+t))\,dt
 =\frac{B(\alpha z)-B(\alpha(z+R))}{\alpha}
 \xrightarrow[R\to\infty]{}\frac{B(\alpha z)}{\alpha},
 \qquad P'(z)=-A(\alpha z).
\]

\begin{lemma}[Regularity of the quotient]\label{rw25:quotient}
The function $A$ has no zeros in the sector $-5\pi/6\le\arg w\le\pi/6$ and $A(0)\ne0$. In particular,
\[
 g(z)=\frac{P(z)}{P'(z)}=-\frac{\alpha^{-1}B(\alpha z)}{A(\alpha z)}
\]
is analytic in a neighborhood of each point of the closed lower half-plane.
\end{lemma}
\begin{proof}
Let $A(w_0)=0$, $w_0=u+iv$ and $f(t)=A(w_0+t)$. We first consider the decay at infinity. For $t\ge1$, we take $h=\sqrt t$ in the contour integral. Completing the square, we have
\[
 \Re\big((h+iy)^3/3-(w_0+t)(h+iy)\big)
 =-\tfrac23 t^{3/2}-u\sqrt{t}
  -\sqrt{t}\big(y-v/(2\sqrt{t})\big)^2+v^2/(4\sqrt{t}).
\]
Differentiating under the integral gives the additional factor $-(h+iy)$ for $f'$.
Integrating the Gaussian with and without this factor, we get
$|f(t)|+|f'(t)|\lesssim_{w_0}(1+t)e^{-ct^{3/2}}$ for large $t$.
Therefore, the energy integrals converge and $f'(R)\overline{f(R)}\to0$. Taking the inner product of
$f''=(t+w_0)f$ with $f$ on $[0,R]$, we have
\[
 \int_0^R \big(|f'|^2+(t+w_0)|f|^2\big)\,dt
 =[f'\overline f]_0^R\xrightarrow[R\to\infty]{}0 .
\]
Since $A\not\equiv0$, $\int_0^\infty|f|^2\,dt>0$. By the imaginary
and real parts, we get $\Im w_0=0$ and
\[
 w_0=-\frac{\int_0^\infty(|f'|^2+t|f|^2)\,dt}{\int_0^\infty|f|^2\,dt}<0 .
\]
Therefore, all zeros of $A$ are real and negative, and the rotated closed lower half-plane does not contain them.
\end{proof}

\subsection{The exterior estimate}
\begin{lemma}[Logarithmic derivative on the exterior sector]\label{rw25:exterior}
If $\Im z\le0$ and $|z|\ge16$, then $P(z)\ne0$ and
\[
 -\Re\frac{P'(z)}{P(z)}\ge \tfrac14 |z|^{1/2}.
\]
\end{lemma}
\begin{proof}
Let $w=\alpha z$ and $q=\sqrt w$ with $\Re q>0$.
For $-5\pi/6\le\arg w\le\pi/6$, we have
$m_q\ge\cos(5\pi/12)>1/4$, so that the
two relative errors in Lemma~\ref{detailD:gauss} are at most $14|q|^{-3}$ and $24|q|^{-3}$.
In particular, $I\ne0$. For $E=J/I$, we have
\[
 |E-1|\le\frac{24}{|q|^3-14}\le\frac{24}{50}<\frac12 .
\]
Therefore, $E\ne0$ and $P(z)\ne0$. Squaring
$|1-E^{-1}|<\tfrac12|E^{-1}|$ and completing the square, we get
$|E^{-1}-4/3|<2/3$. The number $u=\alpha q/|q|$
satisfies $|u|=1$ and $|\arg u|\le\pi/4$. Therefore,
\[
 -\Re\frac{P'(z)}{P(z)}
 =|q|\Re(uE^{-1})
 > |q|\left(\frac{4}{3}\cos(\pi/4)-\frac{2}{3}\right)
 >\tfrac14|q|. \qedhere
\]
\end{proof}
\subsection{A rational certificate on the real Airy diameter}
\label{engairy:certificate}
Let
$A_0(z)=\alpha\int_0^\infty\operatorname{Ai}(\alpha(z+t))\,dt$.
Since $A_0(z)=B(\alpha z)=\alpha P(z)$, by Lemma~\ref{rw25:quotient},
$A_0'(\AiryAbscissa)\ne0$ for real $\AiryAbscissa$. By
\[
 |A_0'(\AiryAbscissa)|^2\Re g(\AiryAbscissa)
    =\Re\big(A_0'(\AiryAbscissa)\overline{A_0(\AiryAbscissa)}\big)
    =\tfrac12\frac{d}{d\AiryAbscissa}|A_0(\AiryAbscissa)|^2,
\]
the estimate on the real diameter reduces to a strict upper bound for a product.
We enclose the real and imaginary parts of each factor in rational
intervals.

\begin{lemma}[Bounds for the Airy data at zero]\label{rw25:seeds}
Let $a=\operatorname{Ai}(0)$ and $b=-\operatorname{Ai}'(0)$. Then $A_0(0)=1/3$ and
\[
 a=\frac{\sqrt3}{2\pi}\int_0^\infty e^{-t^3/3}\,dt,
 \qquad b=\frac{\sqrt3}{2\pi}\int_0^\infty te^{-t^3/3}\,dt.
\]
For $j=0,1$, let
\[
 T_0=9^{j+1}/(j+1),\qquad
 T_{k+1}=-\frac{243(3k+j+1)}{(k+1)(3k+j+4)}T_k,
 \qquad S=\sum_{k=0}^{1000}T_k.
\]
Then the integral $\int_0^\infty t^j e^{-t^3/3}dt$ lies between $S+T_{1001}$ and $S+9^{j-2}2^{-243}$.
\end{lemma}
\begin{proof}
\emph{Step 1. The integral formulas.} We connect $h\pm iR$ horizontally with the points
$R/\sqrt3\pm iR$ on the rays $\arg t=\pm\pi/3$.
On both segments, $t=u\pm iR$ and
$\Re(t^3/3)=u^3/3-uR^2\le-8uR^2/9\le-8hR^2/9$, so that
the integrals over them tend to zero as $R\to\infty$. Parametrizing the lower ray toward zero and the upper ray away from zero, for $j=0,1$, we get
\[
 (-1)^j A^{(j)}(0)
 =\frac{e^{i(j+1)\pi/3}-e^{-i(j+1)\pi/3}}{2\pi i}
    \int_0^\infty u^j e^{-u^3/3}\,du
 =\frac{\sqrt3}{2\pi}\int_0^\infty u^j e^{-u^3/3}\,du .
\]
For $B(0)$, we deform the contour around the pole along an arc of radius $\rho$.
On each ray, $dt/t=du/u$, so that the integrals over the two rays cancel for
every $\rho>0$. The arc gives
\[
 B(0)=\frac{1}{2\pi}\int_{-\pi/3}^{\pi/3}
       \exp(\rho^3e^{3i\theta}/3)\,d\theta
 \xrightarrow[\rho\downarrow0]{}\frac13 .
\]

\emph{Step 2. The enclosures.} For $0\le t\le9$, let $\zeta=t^3/3$. By Taylor's formula with integral remainder, we have
\[
 e^{-\zeta}-\sum_{k=0}^{m}\frac{(-\zeta)^k}{k!}
 =\frac{(-1)^{m+1}}{m!}\int_0^{\zeta} e^{-s}(\zeta-s)^m\,ds .
\]
For $P_m(\zeta)=\sum_{k=0}^m(-\zeta)^k/k!$, the remainder has the sign
$(-1)^{m+1}$ for $\zeta>0$. Therefore,
\[
 P_{1001}(t^3/3)\le e^{-t^3/3}\le P_{1000}(t^3/3)
 \qquad(0\le t\le9).
\]
Multiplying by $t^j$ and integrating over $[0,9]$, we get the terms
\[
 T_k=\frac{(-1)^k9^{3k+j+1}}{3^k k!(3k+j+1)},\qquad
 \frac{T_{k+1}}{T_k}
 =-\frac{243(3k+j+1)}{(k+1)(3k+j+4)} .
\]
On $t\ge9$, since $t^{j-2}$ is decreasing, we have
\[
 \int_9^\infty t^j e^{-t^3/3}\,dt
 \le 9^{j-2}\int_9^\infty t^2e^{-t^3/3}\,dt
 =9^{j-2}e^{-243}\le9^{j-2}2^{-243}.
\]
\end{proof}

For the finite computation, let $D=10^{100}$, and enclose $\sqrt3$ by $[m/D,(m+1)/D]$ with $m=\lfloor\sqrt{3D^2}\rfloor$.
For $q=5,239$, put $s_q=\sum_{k=0}^{79}(-1)^k/((2k+1)q^{2k+1})$.
Integrating the finite geometric series for $(1+t^2)^{-1}$ gives
\[
 0<\arctan(1/q)-s_q=\int_0^{1/q}\frac{t^{160}}{1+t^2}\,dt
 <\frac{1}{161q^{161}}=:e_q .
\]
Since $(5+i)^4(239-i)=114244(1+i)$ and
$0<4\arctan(1/5)-\arctan(1/239)<4/5$, taking arguments yields
Machin's identity. Thus the endpoints used for $\pi$ are
\[
 16s_5-4(s_{239}+e_{239})<\pi<16(s_5+e_5)-4s_{239}.
\]
We multiply the intervals in Lemma~\ref{rw25:seeds} by the interval for $\sqrt3/(2\pi)$ and round outward to $D^{-1}\mathbb Z$.
The sums in Lemma~\ref{rw25:seeds} and in the arctangent formula are
evaluated as exact fractions before this last rounding.
In the Taylor recurrence and the computation on the cells,
both endpoints of the intervals are rounded outward to the grid $D^{-1}\mathbb Z$.
A complex box is the Cartesian product of two real intervals.
We denote $|I|_*=\max(|\inf I|,|\sup I|)$ for a real interval, and for a complex box or a complex number, $|\cdot|_*$ is the
larger of the two values for its components.

\begin{lemma}[Uniform truncation on the real diameter]\label{rw25:taylor}
For $A_0(16t)=\sum_{k\ge0}B_k t^k$ and $j=0,1,2$, the real and imaginary parts of
\[
 \frac{d^j}{dt^j}\left(A_0(16t)-\sum_{k=0}^{360}B_k t^k\right)
\]
have absolute value at most $\tau=10^{-42}$ for $|t|\le1$. The same bound holds for the derivatives with respect to $\AiryAbscissa=16t$.
\end{lemma}
\begin{proof}
Let $F(t)=A_0(16t)$. By $A_0'=-\alpha A(\alpha \AiryAbscissa)$,
$A''(w)=wA(w)$ and $\alpha^3=i$, we have
\[
 A_0'''(\AiryAbscissa)=-\alpha^3 A''(\alpha \AiryAbscissa)
           =-\alpha^4 \AiryAbscissa A(\alpha \AiryAbscissa)=i\AiryAbscissa A_0'(\AiryAbscissa),
 \qquad F'''(t)=4096\,it F'(t).
\]
Since $B_0=A_0(0)$, $B_1=16A_0'(0)$ and $B_2=128A_0''(0)$, we have
\[
 B_0=1/3,\qquad B_1=-8a(\sqrt3+i),\qquad B_2=64b(1+i\sqrt3).
\]
Comparing the coefficients of $t^k$ in the equation
for $F$, we get
\[
 (k+1)(k+2)(k+3) B_{k+3}=4096\,i k B_k\qquad(k\ge0).
\]
We compute the real and imaginary parts of $B_0,\dots,B_{363}$ by this recurrence with outward rounding. With $(k)_j=k!/(k-j)!$, the last three coefficients satisfy
\[
 \sum_{k=361}^{363}(k)_j |B_k|_*<10^{-73}\qquad(j=0,1,2).
\]
For $j\le2$, let $u_{k,j}=(k)_j\max(|\Re B_k|,|\Im B_k|)$
with the exact coefficients. The multiplication by $i$ interchanges the two
absolute values. Therefore, for $k\ge361$, we have
\[
 u_{k+3,j}=
 \frac{4096 k (k+3)_j}{(k+1)(k+2)(k+3)(k)_j}\,u_{k,j}
 \le \frac{4096}{(k-1)(k+1)}u_{k,j}
 \le\tfrac1{30}u_{k,j}.
\]
Here $30\cdot4096<361^2-1$, and the recurrence at $k=0$ gives
$B_3=0$, hence $u_{3m,j}=0$ for $m\ge1$.
Summing over the residue classes modulo three, we get
\[
 \sum_{k\ge361}u_{k,j}
 \le\sum_{p=0}^{\infty}30^{-p}\sum_{k=361}^{363}u_{k,j}
 <\tfrac{30}{29}\,10^{-73}<\tau .
\]
The bound with respect to $\AiryAbscissa$ follows from $d^j/d\AiryAbscissa^j=16^{-j}d^j/dt^j$.
\end{proof}

\begin{lemma}[Enclosures on a real cell]\label{rw25:cell}
Let $[c-h,c+h]\subset[-16,16]$ with $h=1/32$, let $V_j$ enclose
$A_0^{(j)}(c)$ for $j=0,1,2$, and let $w=|V_1|_*$, $v=|V_2|_*$ and
\[
 M_*=\left\lceil\frac{w+hv}{1-8h^2}\right\rceil_D,\qquad
 d_0=\lceil hM_*\rceil_D,\qquad d_1=\lceil hv+8h^2M_*\rceil_D,
\]
where $\lceil\cdot\rceil_D$ denotes rounding upward to $D^{-1}\mathbb Z$.
For each component $p\in\{\mathrm{real},\mathrm{imag}\}$ and $j=0,1$, we have
\[
 (A_0^{(j)}(\AiryAbscissa))_p\in W_{j,p}:=V_{j,p}+[-d_j,d_j],
 \qquad |\AiryAbscissa-c|\le h .
\]
\end{lemma}
\begin{proof}
Let $M=\sup_{|s|\le h}|A_0'(c+s)|_*$. By Taylor's formula and
$A_0'''(\AiryAbscissa)=i\AiryAbscissa A_0'(\AiryAbscissa)$, we have
\[
 A_0'(c+s)=A_0'(c)+sA_0''(c)
   +s^2\int_0^1(1-u)i(c+us)A_0'(c+us)\,du .
\]
Since $|c+us|\le16$ on the cell, we obtain
\[
 |A_0'(c+s)-A_0'(c)|_*\le hv+8h^2M,\qquad
 |A_0(c+s)-A_0(c)|_*\le hM,\qquad M\le w+hv+8h^2M .
\]
By the last inequality, $M\le M_*$, and the first two inequalities
give the enclosures.
\end{proof}

\begin{lemma}[Sign on the real diameter]\label{rw25:diameter}
For every real $\AiryAbscissa\in[-16,16]$, we have
\begin{equation}\label{engairy:diameter}
 \Re\big(A_0'(\AiryAbscissa)\overline{A_0(\AiryAbscissa)}\big)<0.
\end{equation}
Moreover, the values $b_{\mathcal B}$ in the last row of the following table are upper bounds for the left-hand side on the
corresponding blocks $\mathcal B$.
\[
\setlength{\arraycolsep}{3pt}\begin{array}{c|rrrrrrrr}
\text{left endpoint}&-16&-12&-8&-4&0&4&8&12\\
\text{interval length}&4&4&4&4&4&4&4&4\\
\text{upper bound}&-10^{14}&-10^7&-10&-10^{-2}&-10^{-6}&-10^{-12}&-10^{-20}&-10^{-29}
\end{array}.
\]
\end{lemma}
\begin{proof}
\emph{Step 1. The boxes.} We divide the diameter into the $512$ cells $[k/16,(k+1)/16]$,
$-256\le k<256$, with the centers $c=(2k+1)/32$. For each $j=0,1,2$,
we evaluate
\[
 \sum_{n=j}^{360}\frac{(n)_j B_n}{16^j}\left(\frac{c}{16}\right)^{n-j}
\]
by Horner's rule with outward rounding in each component, and enlarge
each component of the resulting box by $[-\tau,\tau]$. By Lemma~\ref{rw25:taylor}, this gives $V_j$,
and by Lemma~\ref{rw25:cell}, we get the
boxes $W_{j,p}$ on the whole cell.

\emph{Step 2. The finite check.} We write $W_{j,p}=[a_{j,p}/D,b_{j,p}/D]$ and define
\[
 H_p(k)=\left\lceil
 \frac{\max\{uv:\ u\in\{a_{0,p},b_{0,p}\},
                       \ v\in\{a_{1,p},b_{1,p}\}\}}{D}\right\rceil .
\]
Each block $\mathcal B$ in the table consists of $64$ cells, and the finite check is
\[
 \max_{k\in\mathcal B}\big(H_{\mathrm{real}}(k)+H_{\mathrm{imag}}(k)\big)
 \le D b_{\mathcal B}.
\]
For every $\AiryAbscissa$ in a cell $k$ in $\mathcal B$, by the enclosures, we obtain
\[
 D\,\Re\big(A_0'(\AiryAbscissa)\overline{A_0(\AiryAbscissa)}\big)
 \le H_{\mathrm{real}}(k)+H_{\mathrm{imag}}(k)
 \le D b_{\mathcal B}<0 .
\]
For a reproducible check, put
$U_{\mathcal B}=\max_{k\in\mathcal B}(H_{\mathrm{real}}(k)+H_{\mathrm{imag}}(k))$.
In the order of the table, the integer divisions give
\[
 \left(\left\lfloor\frac{-100 U_{\mathcal B}}{D|b_{\mathcal B}|}\right\rfloor\right)_{\mathcal B}
 =(359,100,137,997,623,313,330,147).
\]
Each integer is at least $100$, as required.

The script \path{Hagen-Poiseuille-checks.py} verifies
the three Taylor tail bounds and all $512$ cell inequalities using
integers and the standard Python class \texttt{Fraction}.
\end{proof}

\subsection{The half-plane estimate and wall moment}

\begin{proof}[Proof of Proposition~\ref{rw25:airy}]
\emph{Step 1. The boundary of the half-disk.} Let $g=P/P'$ and $K=\{z:\Im z\le0,\ |z|\le16\}$. By
Lemma~\ref{rw25:quotient}, $g$ is holomorphic in a neighborhood of $K$.
By Lemma~\ref{rw25:diameter}, $P\ne0$ on the real diameter and
\[
 b_0:=\min_{-16\le\AiryAbscissa\le16}
        \left(-\Re\frac{P'(\AiryAbscissa)}{P(\AiryAbscissa)}\right)>0 .
\]
Indeed, $P'/P=A_0'/A_0$, and this function is continuous.
By Lemma~\ref{rw25:exterior}, $-\Re(P'/P)\ge1$ on the
semicircle. Therefore, on the whole boundary of $K$, we have $g\ne0$ and
$\Re(1/g)<-\beta$ with $\beta=\tfrac12\min(1,b_0)$.

\emph{Step 2. The maximum modulus principle.} On the boundary of $K$, we have
\[
 |1+2\beta g|^2-1
   =4\beta |g|^2\bigl(\Re(1/g)+\beta\bigr)<0 .
\]
By the maximum modulus principle, $|1+2\beta g|<1$ in $K$.
Therefore, $g\ne0$ and $-\Re(P'/P)>\beta$ in $K$, where
$1+|z|^{1/2}\le5$. Outside $K$, we have
$|z|^{1/2}\ge \frac45(1+|z|^{1/2})$. By Lemma~\ref{rw25:exterior}, we obtain the
second inequality with $\kappa=\min(\beta/5,1/5)$. Finally,
\[
 \log\frac{|P(z+y)|}{|P(z)|}
 =\int_0^y \Re\frac{P'(z+t)}{P(z+t)}\,dt\le-\kappa y .
\]
\end{proof}

\Needspace{22\baselineskip}
\begin{corollary}[Lower bound for the Laplace wall moment]\label{node:airy-laplace}
Let $\Im z\le0$, $d>0$, $\sigma\ge0$ and
\[
 V_{z,d}(y)=\frac{A(\alpha(z+dy))}{A(\alpha z)},\qquad
 M_\sigma(z,d)=\int_0^\infty e^{-\sigma y}V_{z,d}(y)\,dy .
\]
With $\kappa$ from Proposition~\ref{rw25:airy}, we have
\begin{equation}\label{node:airy-moment-bound}
 |M_\sigma(z,d)|
 \ge \frac{\kappa|P(z)|}{(\sigma+\kappa d)|A(\alpha z)|}>0 .
\end{equation}
In particular, the lower bound is uniform for these
parameters in compact sets with $d>0$.
\end{corollary}
\begin{proof}
Let $p(y)=P(z+dy)$. Then $p'(y)=-dA(\alpha(z+dy))$, where
$A(\alpha z)\ne0$ by Lemma~\ref{rw25:quotient}. Integrating by parts and using the decay in
Lemma~\ref{detailD:gauss}, we have
\[
 dA(\alpha z)M_\sigma(z,d)=p(0)-\sigma\int_0^\infty e^{-\sigma y}p(y)\,dy .
\]
By Proposition~\ref{rw25:airy}, $|p(y)|\le e^{-\kappa d y}|p(0)|$.
Therefore, we obtain
\[
 d|A(\alpha z)|\,|M_\sigma(z,d)|
 \ge |p(0)|\left(1-\sigma\int_0^\infty e^{-(\sigma+\kappa d)y}\,dy\right)
 =|P(z)|\frac{\kappa d}{\sigma+\kappa d}.
\]
The right-hand side of~\eqref{node:airy-moment-bound} is positive
and continuous in the parameters.
\end{proof}

\section[Coordinate inverse and continuation]{The coordinate inverse and continuation at finite time}\label{egc:main}
In this appendix, we prove \eqref{engnl:inverse} at the exponent $s=1/2$ used in Theorem~\ref{eng:main}, with $A_s,I_s,B_s,E_1$ as in Section~\ref{engnl:section}, and we construct the nonlinear coordinates on finite time intervals.
On the unit disk $D$, we write $r=|\PlanePoint|$, $w=r^{-s}$,
$\Omega=\PlanePoint^\perp\cdot D_{\PlanePoint}=\partial_\theta$ and $E=\PlanePoint\cdot D_{\PlanePoint}=r\partial_r$.
Angular derivatives act on Cartesian components, and
$\|h\|_{2,w}^2=\int_D |h(\PlanePoint)|^2 r^{-2s}\,d\PlanePoint$.
We use $P=\partial_t-\nu\Delta_{\PlanePoint}$ in coordinate time for the linear
estimate and in physical time for the local existence argument.

The order of the argument is as follows. We first estimate smooth
solutions of the linear system and construct the inverse for sources
vanishing at the initial time. A reference function then supplies the
prescribed initial derivative in the local construction.
Lemma~\ref{rw22:density} extends the linear estimate to existing
energy solutions. In this appendix we use only the center trace and
product computations in Steps~1 and~2 of
Lemma~\ref{rw04:displacement}. These hold for arbitrary small
coordinates of finite energy. The bound \eqref{engnl:coordinate}
itself is deduced after applying the linear estimate to the residuals.

\subsection{Linear coordinate estimate on the disk}\label{egc:inverse}

Let $\eta(t,\PlanePoint)$ be the displacement and $\alpha(t)$ the perturbation of the
scalar amplitude. We write $d=\operatorname{div}_{\PlanePoint}\eta$ and
$\mathcal T d(t,\PlanePoint)=\int_0^1 (D_{\PlanePoint} d)(t,\rho \PlanePoint)\,d\rho$. In $d(0)$
the argument denotes the center of the disk at the current time, that is,
$d(0)=d(t,0)$. The linearized equations with zero initial data and
$\eta|_{r=1}=0$ read
\begin{equation}\label{egc:linear}
 P\eta=2\nu[\mathcal Td+(d(0)+\alpha)\PlanePoint]+f,\qquad
 \alpha_t+4\nu(d(0)+\alpha)=q.
\end{equation}
For a vector field $f$ on the disk and a scalar function $q$ of time, we set
\[
 \mathcal R=\nu^{-1/2}\|A_s(f_t)\|_{L^2_t}
       +\sqrt\nu\|B_s(f)\|_{L^2_t}+\|I_s(f)\|_{L^\infty_t}
       +\sqrt\nu\|q\|_{L^2_t}.
\]

\begin{proposition}[Linear coordinate inverse]\label{rw22:inverse}
Fix $s=1/2$, $T>0$ and $0<\nu\le1$. Every smooth solution of \eqref{egc:linear} with zero initial data, $\eta|_{\partial D}=0$ and $f(0)|_{\partial D}=0$ satisfies
\begin{equation}\label{rw22:estimate}
 \nu E_1(\eta,1+\alpha;[0,T])\le C\mathcal R .
\end{equation}
The constant is independent of $T$ and $\nu$. The same estimate holds
for energy solutions with the traces of Lemma~\ref{rw22:trace} and
$A_s(\eta_{tt})\in L_t^2$, including those with nonzero $f(0)$ of zero
wall trace. If $\mathcal R<\infty$, $(f,q)\in C([0,T];I_s\times\mathbb R)$ and $f(0)=q(0)=0$, then there is a unique energy solution, obtained by completion.
\end{proposition}
The coupling in \eqref{egc:linear} enters only through the divergence of the displacement. We therefore recover the system from two scalar Dirichlet problems. The reconstruction at the end of the proof verifies the boundary conditions of the vector equation.

\begin{lemma}[Weighted heat and disk elliptic estimates]\label{rw22:heat}
Let $Pz=F$ on $D$, with $z|_{\partial D}=0$. Assume that
$z(0)\in H^1_0(D)$ and $I_s(z(0))<\infty$. Then
\[
 \|(1,w\Omega)D_{\PlanePoint}z\|_{L^\infty L^2}+\sqrt\nu\|w(1,\Omega)D_{\PlanePoint}^2z\|_{L^2 L^2}
 \lesssim I_s(z(0))+\nu^{-1/2}\|A_s(F)\|_{L^2}.
\]
If, moreover, $z(0)=0$ and $F(0)|_{\partial D}=0$, let $\mathcal E_z$ denote $\nu E_1$ with the terms involving the scalar amplitude omitted. Then
\begin{equation}\label{egc:heat}
 \mathcal E_z\lesssim \nu^{-1/2}\|A_s(F_t)\|_{L^2}
               +\sqrt\nu\|B_s(F)\|_{L^2}+\|I_s(F)\|_{L^\infty} .
\end{equation}
\end{lemma}
\begin{proof}
\emph{Step 1. The dilation estimate.} For $b+\beta>0$, we have
\begin{equation}\label{egc:scale}
 \left\|r^{-\beta}\int_0^1t^b g(t\PlanePoint)dt\right\|_2
 \le (b+\beta)^{-1}\|r^{-\beta}g\|_2.
\end{equation}
Indeed, the substitution $\PlanePoint'=t\PlanePoint$ gives $\|r^{-\beta}g(t\,\cdot)\|_2\le t^{\beta-1}\|r^{-\beta}g\|_2$, and by Minkowski's inequality, we have
\[
 \Big\|r^{-\beta}\int_0^1t^b g(t\PlanePoint)\,dt\Big\|_2
 \le\int_0^1t^{b}\|r^{-\beta}g(t\,\cdot)\|_2\,dt
 \le\int_0^1 t^{b+\beta-1}\,dt\;\|r^{-\beta}g\|_2 .
\]
Applying \eqref{egc:scale} with $b=0$ and $\beta=s$ to $(g(\PlanePoint)-g(0))/r=\int_0^1(\partial_r g)(t\PlanePoint)\,dt$, we obtain
\[
 \|r^{-s-1}(g-g(0))\|_2\le s^{-1}\|w\partial_r g\|_2 .
\]

\emph{Step 2. Localization.} Let $(h,G)=(z,F)$ or $(h,G)=(\Omega z,\Omega F)$. Since rotations preserve the disk
and its boundary, we have $Ph=G$ and $h|_{r=1}=0$. Taking the $L^2$ inner product with
$-\Delta h$ and using Young's inequality, we get
\[
 \frac{d}{dt}\|D_{\PlanePoint}h\|_2^2+\nu\|\Delta h\|_2^2
       \le \nu^{-1}\|G\|_2^2 .
\]
Let $\chi(r)$ be a cutoff equal to one on $r\le1/2$ and to zero on $r\ge3/4$, and
extend $\chi h$ by zero to the plane. Then
\[
 P(\chi h)=g,\qquad
 g=\chi G-\nu(2D_{\PlanePoint}\chi\cdot D_{\PlanePoint}h+h\Delta\chi).
\]
Since $w\asymp1$ on the support of $D_{\PlanePoint}\chi$, by
$\|h\|_{H^2(D)}\lesssim\|\Delta h\|_2$ and the energy bound, we have
\[
 \|w(g-\chi G)\|_{L_t^2L^2}
 \lesssim \nu\|\Delta h\|_{L_t^2L^2}
 \lesssim \sqrt\nu\|D_{\PlanePoint}h(0)\|_2+\|G\|_{L_t^2L^2}.
\]
The energy bound also controls the derivatives on $r>1/2$, where the
weight is bounded.

\emph{Step 3. The weighted heat estimate.} Let $K_{\nu t}(\PlanePoint)=(4\pi\nu t)^{-1}\exp(-|\PlanePoint|^2/(4\nu t))$.
By Duhamel's formula, we have
\[
 \chi h(t)=K_{\nu t}*(\chi h(0))+\int_0^t K_{\nu(t-y)}*g(y)\,dy .
\]
By the substitution $u=|\PlanePoint|^2/(\nu t)$ in the Gaussian bounds, we get, for $\PlanePoint\ne0$,
\[
 \int_0^\infty\nu|D_{\PlanePoint}^2K_{\nu t}(\PlanePoint)|\,dt
       +\left(\int_0^\infty \nu|D_{\PlanePoint}K_{\nu t}(\PlanePoint)|^2\,dt\right)^{1/2}
       +\sup_{t>0}|K_{\nu t}(\PlanePoint)|\le C|\PlanePoint|^{-2}.
\]
The first two kernels satisfy the $L^2$ bounds
\[
 \frac{\nu|\xi|^2}{|i\omega+\nu|\xi|^2|}\le1,\qquad
 \int_0^\infty\nu|\xi|^2e^{-2\nu t|\xi|^2}\,dt=\frac12\quad(\xi\ne0),
\]
by Plancherel's identity in space-time and in space, respectively, and the convolution with $K_{\nu t}$ at fixed time has $L^2$ operator norm at most
one. By the annular argument in the proof of Lemma~\ref{rw04:stokes}, we obtain the summable dyadic bound
$C2^{-(1-s)|i-j|}$ in each case, with the weight $w$ or $w^{-1}$.
In particular, for a test field $b$, we have
\begin{align*}
 \left|\int_0^t(g(y),D_{\PlanePoint}K_{\nu(t-y)}*b)\,dy\right|
 &\le\|wg\|_{L_t^2L^2}
       \left(\int_0^t\|w^{-1}D_{\PlanePoint}K_{\nu(t-y)}*b\|_2^2\,dy\right)^{1/2}\\
 &\le C\nu^{-1/2}\|wg\|_{L_t^2L^2}\|w^{-1}b\|_2 .
\end{align*}
By duality, the forced gradient is bounded uniformly in time. For the initial
part, we apply the square-function and fixed-time bounds to $D_{\PlanePoint}(\chi h(0))$, whose weighted norm is bounded by $CI_s(z(0))$ by
\eqref{engnl:mean-embedding}. This proves the first estimate.

\emph{Step 4. Elliptic estimates.} For $z|_{\partial D}=0$, we have
\begin{align*}
 \|z\|_2+\|(1,w\Omega)D_{\PlanePoint}^3z\|_2&\lesssim I_s(\Delta z),\\
 \|z\|_2+\|w(1,\Omega)D_{\PlanePoint}^4z\|_2&\lesssim B_s(\Delta z).
\end{align*}
To prove them near the axis, we extend $\chi z$ by zero to the plane and set
$g=\Delta(\chi z)=\chi\Delta z+2D_{\PlanePoint}\chi\cdot D_{\PlanePoint}z+z\Delta\chi$. For
$|\beta|=1,2$ and $\xi\ne0$, we have
\[
 \widehat{\partial_{\PlanePoint}^\beta \partial_i\partial_j(\chi z)}(\xi)
   =\frac{\xi_i\xi_j}{|\xi|^2}\widehat{\partial_{\PlanePoint}^\beta g}(\xi).
\]
Let $j=|\beta|$ and $f=\Delta z$. The weighted annular estimate for this
multiplier and $w\asymp1$ away from the axis give
\begin{align*}
 \|wD_{\PlanePoint}^{j+2}z\|_2
 &\lesssim\|wD_{\PlanePoint}^j f\|_2+\|z\|_{H^{j+2}}
 \lesssim\|wD_{\PlanePoint}^j f\|_2+\|f\|_{H^j}.
\end{align*}
Here we used Lemma~\ref{rw23:scalar}, which requires no boundary condition
on $f$. Apply this estimate also to $\Omega z$, since
$\Delta\Omega z=\Omega f$ and $\Omega z|_{\partial D}=0$. Commuting
$\Omega$ past $D_{\PlanePoint}^i$ costs only derivatives of order $i$, so
\[
 \|w(1,\Omega)D_{\PlanePoint}^{j+2}z\|_2
 \lesssim \|f\|_2+\|w(1,\Omega)D_{\PlanePoint}^j f\|_2 .
\]
Indeed, $\|\Omega f\|_2\le\|D_{\PlanePoint}f\|_2$ and
$\|f\|_{H^j}\lesssim\|f\|_2+\|D_{\PlanePoint}^jf\|_2$.
For $j=1$ we use \eqref{engnl:mean-embedding} on $f$, and for $j=2$
the right-hand side is $B_s(f)$.
For homogeneous Neumann data, we normalize the mean and use
$\partial_r\Omega z=\Omega\partial_r z=0$ on the circle.

\emph{Step 5. Proof of \eqref{egc:heat}.} Since $z(0)=0$, the equation $Pz_t=F_t$ has the initial value
\[
 z_t(0)=\nu\Delta z(0)+F(0)=F(0),
\]
which belongs to $H^1_0(D)$ by $I_s(F(0))<\infty$,
\eqref{engnl:mean-embedding} and $F(0)|_{\partial D}=0$. By the first estimate, we have
\[
 \|(1,w\Omega)D_{\PlanePoint}z_t\|_{L^\infty L^2}+\sqrt\nu\|w(1,\Omega)D_{\PlanePoint}^2z_t\|_{L^2 L^2}
 \lesssim \|I_s(F)\|_{L^\infty}+\nu^{-1/2}\|A_s(F_t)\|_{L^2} .
\]
By $\nu\Delta z=z_t-F$ and Step~4, we have
\begin{align*}
 \nu\big(\|z\|_2+\|(1,w\Omega)D_{\PlanePoint}^3z\|_2\big)&\lesssim I_s(z_t)+I_s(F),\\
 \nu\big(\|z\|_2+\|w(1,\Omega)D_{\PlanePoint}^4z\|_2\big)&\lesssim B_s(z_t)+B_s(F).
\end{align*}
Taking the $L^\infty_t$ norm of the first line and $\sqrt\nu$ times the $L^2_t$ norm of the second line, we obtain \eqref{egc:heat}.
\end{proof}

\subsection{Scalar reduction and angular estimates}

Let $Sf(\PlanePoint)=\int_0^1t f(t\PlanePoint)\,dt$, $H=\alpha W-2\PlanePoint\cdot\eta$ and $u=d+\alpha+EH/2$, and define
\[
 M=\sqrt\nu\|H\|_{L^2 H^4}
        +\nu^{-1/2}\big(\|B_s(f)\|_{L^2}+\|q\|_{L^2}\big).
\]

\begin{lemma}[Triangular Dirichlet system]\label{rw22:scalar}
Under the assumptions of Proposition~\ref{rw22:inverse}, the functions $H,u$ have zero initial and boundary values and satisfy
\begin{equation}\label{egc:Hu}
 PH=Wq-2\PlanePoint\cdot f,\quad (P-2\nu S\Delta)u=G_0,
 \quad G_0=-2\nu\Delta H+\operatorname{div}f+Wq-E(\PlanePoint\cdot f).
\end{equation}
\begin{equation}\label{egc:H}
 \nu\|H\|_{L^\infty H^3}+\nu^{3/2}\|H\|_{L^2H^4}
 +\sqrt\nu\|D_{\PlanePoint}^2H_t\|_{L^2L^2}\lesssim\mathcal R .
\end{equation}
\begin{equation}\label{egc:ordinary}
 \|(1,\Omega^2)u\|_{L^\infty H^1}
 +\sqrt\nu\|(1,\Omega^2)u\|_{L^2 H^2}\lesssim M.
\end{equation}
In particular, $\nu M\lesssim\mathcal R$.
\end{lemma}
\begin{proof}
\emph{Step 1. The equations.} For a smooth function $k$, we have
\[
 \PlanePoint\cdot\mathcal Tk=k-k(0),\quad
 \operatorname{div}\mathcal Tk=\int_0^1 t\Delta k(t\PlanePoint)\,dt=S\Delta k,
 \quad S(E+2)k=\int_0^1\partial_t[t^2k(t\PlanePoint)]\,dt=k .
\]
By $P(\PlanePoint\cdot\eta)=\PlanePoint\cdot P\eta-2\nu d$, $\Delta W=-4$ and $\PlanePoint\cdot P\eta=2\nu[d-d(0)+(d(0)+\alpha)r^2]+\PlanePoint\cdot f$, we get
\begin{align*}
 PH&=\alpha_t W+4\nu\alpha
       -4\nu[d-d(0)+(d(0)+\alpha)r^2]-2\PlanePoint\cdot f+4\nu d\\
   &=[\alpha_t+4\nu(d(0)+\alpha)]W-2\PlanePoint\cdot f=Wq-2\PlanePoint\cdot f .
\end{align*}
Taking the divergence of \eqref{egc:linear} and using $\operatorname{div}\mathcal Td=S\Delta d$ and $\operatorname{div}\PlanePoint=2$, we get
\[
 P(d+\alpha)=2\nu S\Delta d+\operatorname{div}f+q .
\]
By $\Delta E-E\Delta=2\Delta$, $S(E+2)=I$ and $d=u-\alpha-EH/2$, we obtain
\begin{align*}
 Pu&=2\nu S\Delta u-\nu S(E+2)\Delta H+\operatorname{div}f+q
        +\tfrac12 E(Wq-2\PlanePoint\cdot f)-\nu\Delta H\\
   &=2\nu S\Delta u-2\nu\Delta H+\operatorname{div}f+Wq-E(\PlanePoint\cdot f).
\end{align*}
At $r=1$, the tangential derivatives of $\eta$ vanish, so that
\[
 d=\PlanePoint\cdot\partial_r\eta,\qquad \partial_rH=-2(\alpha+d),\qquad u=0 .
\]

\emph{Step 2. Proof of \eqref{egc:H}.} Let $H_q$ be the part of $H$ forced by $Wq$, and let $k=-\Delta H_q$. Since $W$, $H_q$ and $\partial_tH_q$ vanish on $\partial D$, we have
\[
 Pk=4q,\qquad k(0)=0,\qquad k|_{\partial D}=0,\qquad
 \tfrac12\partial_t\|D_{\PlanePoint}k\|_2^2+\tfrac\nu2\|\Delta k\|_2^2
       \le 8|D|\nu^{-1}|q|^2.
\]
By the Dirichlet elliptic estimates and $\partial_t k=\nu\Delta k+4q$, we get
\[
 \nu\|H_q\|_{L^\infty H^3}+\nu^{3/2}\|H_q\|_{L^2 H^4}
  +\sqrt\nu\|D_{\PlanePoint}^2\partial_tH_q\|_{L^2L^2}\lesssim\sqrt\nu\|q\|_{L^2}.
\]
For the other source, we apply \eqref{egc:heat} with $F=-2\PlanePoint\cdot f$, where the multiplication by $\PlanePoint$
is bounded in $A_s,I_s,B_s$ by Lemma~\ref{rw04:coeff}.
The two bounds for $\alpha$ follow from $H(0)=\alpha$.

\emph{Step 3. Proof of \eqref{egc:ordinary}.} For each angle, let $B_f(r)=\int_0^r y f(y)\,dy$. Then $Sf=B_f/r^2$ and
\begin{align*}
 \operatorname{Re}(Sf,f)_{L^2(D)}
 &=\tfrac12\int_{\mathbb T}\int_0^1 r^{-2}\partial_r|B_f|^2\,dr\,d\theta\\
 &=\tfrac12\int_{\mathbb T}|B_f(1)|^2\,d\theta+
       \int_{\mathbb T}\int_0^1 |B_f|^2 r^{-3}\,dr\,d\theta\ge0 ,
\end{align*}
where the lower endpoint term vanishes since $B_f=O(r^2)$ for smooth $f$.
Since rotations commute with $S$ and $\Delta$, the pairs $(v,g)=(u,G_0)$ and $(v,g)=(\Omega^2u,\Omega^2G_0)$ satisfy $(P-2\nu S\Delta)v=g$. Taking the $L^2$ inner product with $-\Delta v$, we get
\[
 \tfrac12\partial_t\|D_{\PlanePoint}v\|_2^2+\nu\|\Delta v\|_2^2
       +2\nu\operatorname{Re}(S\Delta v,\Delta v)
 =-\operatorname{Re}(g,\Delta v).
\]
The term with $S$ is nonnegative, and $|(g,\Delta v)|\le(\nu/2)\|\Delta v\|_2^2+(2\nu)^{-1}\|g\|_2^2$. For the source, we have
\begin{equation}\label{egc:G}
 \|G_0\|_2+\|w(1,\Omega)D_{\PlanePoint} G_0\|_2+\|r^{-1-s}\Omega^2G_0\|_2
 \lesssim \nu\|H\|_{H^4}+B_s(f)+|q| .
\end{equation}
Here we used
$|\Omega^2\operatorname{div}f|\le r|D_{\PlanePoint}\Omega\operatorname{div}f|$ for $\operatorname{div} f$, the factor $r$ from each contraction with $\PlanePoint$
in $E(\PlanePoint\cdot f)$,
$w|\Omega D_{\PlanePoint}^3H|\le r^{1-s}|D_{\PlanePoint}^4H|$ and $\|wD_{\PlanePoint}^3H\|_2\lesssim\|H\|_{H^4}$ for $\Delta H$,
and $\Omega(Wq)=0$.
Integrating in time, we obtain \eqref{egc:ordinary}.
\end{proof}

\begin{lemma}[Coercivity of the differentiated angular operator]\label{rw22:mode}
Let $B_c(r)=\int_0^r yc(y)\,dy$. On the $n$th angular mode, the twice differentiated diffusion has the radial operator
\[
 \mathcal A_{2,n} c=c''+3c'/r-(n^2+4)c/r^2
                       +2(4-n^2)B_c/r^4.
\]
For smooth regular compactly supported $c$ and $n\ne0$,
\[
 -\operatorname{Re}\int_0^\infty\mathcal A_{2,n}c\,\bar c\,dr
 \ge \int_0^\infty\big(|c'|^2+n^2|c|^2/r^2\big)\,dr .
\]
\end{lemma}
\begin{proof}
Differentiating the dilation twice, we get
\[
 \partial_i\partial_j[b(t\PlanePoint)]=t^2(\partial_i\partial_j b)(t\PlanePoint),\qquad
 \mathcal A_2 b=\Delta b+2\int_0^1 t^3(\Delta b)(t\PlanePoint)\,dt .
\]
We write $\Delta_n c=c''+c'/r-n^2c/r^2$. Integrating by parts twice in $y$, we get
\begin{align*}
 r^4\int_0^1 t^3(\Delta_n c)(tr)\,dt
 &=\int_0^r(y^3c''+y^2c'-n^2yc)\,dy\\
 &=r^3c'(r)-2r^2 c(r)+(4-n^2)B_c(r),
\end{align*}
which gives the formula for $\mathcal A_{2,n}$. At $s=1/2$, the weighted radial measure is $dr$, and the drift and nonlocal terms in the quadratic form satisfy
\begin{align*}
 -3\operatorname{Re}\int_0^\infty c'\bar c\,r^{-1}\,dr
   &=-\tfrac32\int_0^\infty |c|^2 r^{-2}\,dr,\\
 \operatorname{Re}\int_0^\infty B_c\bar c\,r^{-4}\,dr
   &=\tfrac12\int_0^\infty (|B_c|^2)'r^{-5}\,dr
    =\tfrac52\int_0^\infty |B_c|^2r^{-6}\,dr .
\end{align*}
Therefore, we have
\begin{equation}\label{egc:coerc}
 -\operatorname{Re}\int_0^\infty\mathcal A_{2,n}c\,\bar c\,dr
 =\int|c'|^2dr+(n^2+5/2)\int |c|^2r^{-2}dr
                      +5(n^2-4)\int |B_c|^2r^{-6}dr .
\end{equation}
Since $B_c'=rc$, integrating by parts and using the Cauchy--Schwarz inequality, we get
\[
 \int_0^\infty |B_c|^2r^{-6}\,dr
 =\frac25\operatorname{Re}\int_0^\infty B_c\bar c\,r^{-4}\,dr
 \le\frac25\left(\int |B_c|^2r^{-6}\right)^{1/2}
             \left(\int |c|^2r^{-2}\right)^{1/2},
\]
where the endpoint terms vanish since $c(r)=O(r^{|n|})$ at zero and $B_c$ is constant beyond the compact support. Therefore,
\[
 \int_0^\infty|B_c|^2r^{-6}\,dr\le\frac4{25}\int_0^\infty|c|^2r^{-2}\,dr .
\]
If $|n|=1$, then $5(n^2-4)=-15$, and the coefficient of $\int|c|^2r^{-2}dr$ in \eqref{egc:coerc} is at least
\[
 n^2+\tfrac52-15\cdot\tfrac4{25}=\tfrac72-\tfrac{12}5=\tfrac{11}{10}\ge n^2 .
\]
If $|n|\ge2$, the last term of \eqref{egc:coerc} is nonnegative and $n^2+5/2\ge n^2$. This completes the proof of the lemma.
\end{proof}

\begin{lemma}[Local angular Hessian of the scalar solution]\label{rw22:interior}
Let $u$ solve \eqref{egc:Hu}, and let $\chi$ be a smooth radial cutoff equal to one near zero and to zero in an outer collar. Set $K_s(u)=\|r^{-1-s}\Omega^2D_{\PlanePoint}^2u\|_2$. Then
\begin{equation}\label{egc:inner}
 \|w\chi\Omega D_{\PlanePoint}^2u\|_{L^\infty L^2}
   +\sqrt\nu\|wD_{\PlanePoint}(\chi\Omega D_{\PlanePoint}^2u)\|_{L^2L^2}\lesssim M,\qquad
 \sqrt\nu\|K_s(u)\|_{L^2}\lesssim M .
\end{equation}
\end{lemma}
\begin{proof}
\emph{Step 1. The localized equation.} Let $Z=\Omega D_{\PlanePoint}^2u$ and $V_*=\chi Z$. Each component of $Z$ has zero angular mean, and
\[
 (\partial_t-\nu\mathcal A_2)V_*=\chi\Omega D_{\PlanePoint}^2G_0-\nu[\mathcal A_2,\chi]Z.
\]
Let $\chi=1$ for $r<r_0$ and $\chi=0$ for $r>r_1$, where $0<r_0<r_1<1$, and let
\[
 J_\chi Z=r^{-4}\int_0^r y(\chi(y)-\chi(r))Z(y)\,dy .
\]
Then
\[
 [\mathcal A_2,\chi]Z
 =2\chi'\partial_r Z+(\chi''+3\chi'/r)Z+2(4+\Omega^2)J_\chi Z .
\]
Since $J_\chi Z=0$ for $r<r_0$, by the Cauchy--Schwarz inequality in $y\,dy$, we have
$\|J_\chi Z\|_{L^2(U)}\le C_\chi\|Z\|_2$ on
$U=\{r_0<r<r_1\}$. Since $J_\chi$ commutes with $\Omega$, integrating by parts in $\theta$, we get
\[
 |(\Omega^2 J_\chi Z,V_*)_{2,w}|
 =|(J_\chi\Omega Z,\Omega V_*)_{2,w}|
 \le C_\chi\|\Omega Z\|_2\|wD_{\PlanePoint}V_*\|_2 .
\]
For the local derivative term, integrating by parts in $r$, we get
\[
 (\chi'\partial_r Z,V_*)_{2,w}
 =-\int_U Z\,\partial_r(\chi'\overline{V_*}w^2r)\,dr\,d\theta .
\]
On $U$, the coefficients and their first derivatives are bounded. Since
each component of $V_*$ has zero angular mean, by Parseval's identity, we have
\[
 \|wV_*/r\|_2\le\|w\Omega V_*/r\|_2\le\|wD_{\PlanePoint}V_*\|_2 .
\]
Combining these bounds, we obtain
\[
 |([\mathcal A_2,\chi]Z,V_*)_{2,w}|
 \le C_\chi\|(1,\Omega)Z\|_2\|wD_{\PlanePoint}V_*\|_2 .
\]

\emph{Step 2. The energy estimate.} For the source, we write $\Omega \partial_i\partial_j G_0
=\partial_i\Omega \partial_j G_0+[\Omega,\partial_i]\partial_j G_0$ and integrate by parts once. Since $|D_{\PlanePoint}w^2|\le 2s w^2/r$, we get
\[
 |(\chi\Omega D_{\PlanePoint}^2G_0,V_*)_{2,w}|\le C\|w(1,\Omega)D_{\PlanePoint}G_0\|_2\|wD_{\PlanePoint}V_*\|_2 .
\]
Applying Lemma~\ref{rw22:mode} to every nonzero angular mode of $V_*$ and using $V_*(0)=0$ and Young's inequality, we obtain
\begin{align*}
 &\|V_*\|_{L^\infty L^2_w}^2+\nu\|wD_{\PlanePoint}V_*\|_{L^2L^2}^2\\
 &\quad\lesssim\nu\|(1,\Omega)Z\|_{L^2L^2}^2+
 \nu^{-1}\|w(1,\Omega)D_{\PlanePoint}G_0\|_{L^2L^2}^2\lesssim M^2
\end{align*}
by \eqref{egc:ordinary} and \eqref{egc:G}. This proves the first two bounds in \eqref{egc:inner}. Where $\chi=1$, the third bound follows from $|\Omega Z|\le r|D_{\PlanePoint}Z|$. On the complementary annulus, it follows from \eqref{egc:ordinary} after commuting the Cartesian derivatives with rotations.
\end{proof}

\subsection{Reconstruction of the drift and existence}

\begin{lemma}[Angular zero mode and nonlocal derivative]\label{rw22:radial}
For smooth regular $u$ with zero wall value, we have
\[
 \|wD_{\PlanePoint}(\chi D_{\PlanePoint}^2u)\|_2\lesssim\|wD_{\PlanePoint}(\chi\Omega D_{\PlanePoint}^2u)\|_2+\|D_{\PlanePoint}^2u\|_2 .
\]
\begin{equation}\label{egc:nonlocal}
 \|w(1,\Omega)D_{\PlanePoint} S\Delta u\|_2\lesssim K_s(u).
\end{equation}
For the solution of \eqref{egc:Hu}, these bounds imply
\[
 \|u_t\|_{L^2L^2}+\|wD_{\PlanePoint}(\chi u_t)\|_{L^2L^2}
 +\|r^{-1-s}\Omega^2u_t\|_{L^2L^2}\lesssim\sqrt\nu M .
\]
\end{lemma}
\begin{proof}
\emph{Step 1. The angular mean.} Let $T=\chi D_{\PlanePoint}^2u$, $T_0=Q_0T$ and $T_\perp=T-T_0$, where the angular mean $Q_0$ is taken on
Cartesian components. For a row $(a(r),b(r))$ of $T_0$, we have
\[
 \operatorname{curl}(a,b)=b'\cos\theta-a'\sin\theta,\qquad
 \int_0^{2\pi}|\operatorname{curl}(a,b)|^2d\theta
              =\pi(|a'|^2+|b'|^2).
\]
By Parseval's identity, we have $\|wD_{\PlanePoint}T_\perp\|_2\le\|wD_{\PlanePoint}\Omega T\|_2$. Since the rows of $D_{\PlanePoint}^2u$ are gradients, their curl vanishes, and we get
\begin{align*}
 (\operatorname{Curl}T)_i
  &=(\partial_1\chi)\partial_i\partial_2u
                       -(\partial_2\chi)\partial_i\partial_1u,\\
 \|wD_{\PlanePoint}T_0\|_2
  &=\sqrt2\|w\operatorname{Curl}(T-T_\perp)\|_2
    \lesssim \|D_{\PlanePoint}^2u\|_2+\|wD_{\PlanePoint}\Omega T\|_2 .
\end{align*}
This proves the first estimate.

\emph{Step 2. Proof of \eqref{egc:nonlocal}.} Let $g=(I-Q_0)\Delta u$. Differentiating $Sg=r^{-2}\int_0^r yg(y)\,dy$, we get
\[
 D_{\PlanePoint} Sg=r^{-1}\{e_r(g-2Sg)+e_\theta S\Omega g\}.
\]
Since $S\Omega=\Omega S$ and $Q_0g=0$ on each circle, by
\eqref{egc:scale} with $(b,\beta)=(1,1+s)$, we get
\[
 \|w(1,\Omega)D_{\PlanePoint}Sg\|_2
 \lesssim\|r^{-1-s}(g,\Omega g,\Omega^2g)\|_2
 \lesssim K_s(u).
\]
For $h=Q_0u$, by the regularity
at zero and $D_+=\partial_1+i\partial_2=e^{i\theta}(\partial_r+i r^{-1}\partial_\theta)$, we have
\begin{align*}
 S\Delta h&=r^{-2}\int_0^r(yh')'dy=h'/r,\qquad
 D_{\PlanePoint}S\Delta h=e_r(h''-h'/r)/r,\\
 Q_{+2}D_+^2u&=D_+^2h=e^{2i\theta}(h''-h'/r).
\end{align*}
Since $|\Omega^2|=4$ on the mode of angular order $+2$, we get
$\|r^{-1-s}(h''-h'/r)\|_2\lesssim K_s(u)$, which also bounds
$\|w\Omega D_{\PlanePoint}S\Delta h\|_2$ by $\Omega e_r=e_\theta$.
This proves~\eqref{egc:nonlocal}.

\emph{Step 3. The time derivative.} We insert $u_t=\nu(I+2S)\Delta u+G_0$. By the first estimate for
$D_{\PlanePoint}(\chi\Delta u)$, \eqref{egc:nonlocal} for $\chi D_{\PlanePoint}S\Delta u$,
$\|S\Delta u\|_2\lesssim\|\Delta u\|_2$ on $\operatorname{supp}D_{\PlanePoint}\chi$ and $\Omega^2S=S\Omega^2$, the
three norms of $u_t$ are bounded by
\[
 C\nu\big(\|wD_{\PlanePoint}(\chi\Omega D_{\PlanePoint}^2u)\|_{L^2_tL^2}
           +\|K_s(u)\|_{L^2_t}+\|u\|_{L^2_t H^2}\big)
 +C\|(G_0,wD_{\PlanePoint}G_0,r^{-1-s}\Omega^2G_0)\|_{L^2_tL^2}
 \lesssim\sqrt\nu M
\]
by \eqref{egc:ordinary}, \eqref{egc:G} and \eqref{egc:inner}.
\end{proof}

\begin{lemma}[Mapping bounds for the reconstructed drift]\label{rw22:drift}
Let $\mathcal Pz=\mathcal Tz+z(0)\PlanePoint$. For every smooth function $z$ on the disk, we have
\begin{align*}
 A_s(\mathcal Pz)&\lesssim \|r^{-1-s}\Omega^2z\|_2+\|wD_{\PlanePoint}(\chi z)\|_2+\|z\|_2,\\
 I_s(\mathcal Pz)&\lesssim \|(1,\Omega^2)z\|_{H^1}+\|w\chi\Omega D_{\PlanePoint}^2z\|_2,\\
 B_s(\mathcal Pz)&\lesssim K_s(z)\qquad(z|_{\partial D}=0).
\end{align*}
\end{lemma}
\begin{proof}
We write $z=h+z_\perp$ with $h=Q_0z$. Along each ray, we have
\begin{align*}
 \mathcal Pz_\perp
 &=e_r\frac{z_\perp}{r}
       +\frac{e_\theta}{r}\int_0^r\frac{\Omega z_\perp(y,\theta)}y\,dy,\\
 \mathcal Ph&=e_r\left(\frac{h-h(0)}r+r h(0)\right).
\end{align*}

\emph{Step 1. The bound for $A_s$.} For the angular term, we apply \eqref{egc:scale} with $(b,\beta)=(-1,1+s)$,
also after one rotation, and we use the angular Poincar\'e inequality for $z_\perp$ and $\Omega z_\perp$. For $q=\chi h$, we have
\begin{align*}
 |h(0)|=\left|\int_0^1 q'(r)\,dr\right|
 &\le\left(\int_0^1r^{2s-1}\,dr\right)^{1/2}
       \left(\int_0^1r^{1-2s}|q'|^2\,dr\right)^{1/2},\\
 \|r^{-1-s}(q-q(0))\|_2&\le s^{-1}\|wD_{\PlanePoint}q\|_2 .
\end{align*}
Since $(1-\chi)/r$ is bounded, this proves the first estimate.

\emph{Step 2. The bound for $I_s$.} Let $E$ denote the right-hand side of the second estimate. By
\eqref{engnl:mean-embedding} for $\chi D_{\PlanePoint}z$, we have
\[
 \|w D_{\PlanePoint}(\chi D_{\PlanePoint}z)\|_2+\|wD_{\PlanePoint}z\|_2\lesssim E,\qquad
 |z(0)|\lesssim\|z\|_2+\|wD_{\PlanePoint}z\|_2 .
\]
Here we used $\|w\chi D_{\PlanePoint}z\|_2\lesssim\|\chi D_{\PlanePoint}z\|_{H^1}$ near the axis and $\|D_{\PlanePoint}z\|_2$ on the complementary
annulus. By \eqref{egc:scale}, we have
$\|\mathcal Tz\|_2\le s^{-1}\|wD_{\PlanePoint}z\|_2$.
It remains to estimate $\Omega D_{\PlanePoint}\mathcal Pz=S(\Omega D_{\PlanePoint}^2z)$.
By \eqref{egc:scale}, the interior part is bounded by $C\|w\chi\Omega D_{\PlanePoint}^2z\|_2$. For the exterior part,
we write $g=D_{\PlanePoint}z$ and $b=1-\chi$ and expand the Cartesian derivatives as
$e_r\partial_r+e_\theta r^{-1}\Omega$. For $G=g$ or $G=\Omega g$, integrating by parts, we get
\[
 r^{-2}\int_0^r y b(y)\partial_y G(y)\,dy
  =r^{-1}b(r)G(r)-r^{-2}\int_0^r (yb(y))'G(y)\,dy .
\]
The other integrands contain at most $\Omega^2g$. All these terms vanish for
$r<r_0$, and their coefficients are bounded for $r\ge r_0$. Therefore, their
weighted $L^2$ norm is bounded by $C\|(1,\Omega^2)z\|_{H^1}$.

\emph{Step 3. The bound for $B_s$.} Let $z|_{r=1}=0$. Since the matrix
$D_{\PlanePoint}\mathcal Pz=S(D_{\PlanePoint}^2z)+z(0)I$ is symmetric, we have $\mathcal Pz=D_{\PlanePoint}p$ for a potential $p$ with zero mean on the disk, and
\[
 \partial_np|_{r=1}=z|_{r=1}=0,\qquad
 g_p:=\Delta p=S\Delta z+2z(0),\qquad \int_D g_p=0.
\]
By the Poincar\'e inequality, we have $\|wg_p\|_2\lesssim\|g_p\|_{H^1}\lesssim\|wD_{\PlanePoint}g_p\|_2$.
By the Neumann estimate in the proof of Lemma~\ref{rw22:heat} for $p$ and
$\Omega p$ and by \eqref{egc:nonlocal}, we get
\[
 B_s(D_{\PlanePoint}p)\lesssim \|wg_p\|_2+\|w(1,\Omega)D_{\PlanePoint}g_p\|_2
 \lesssim K_s(z).
\]
This completes the proof of the lemma.
\end{proof}

\begin{proof}[Proof of Proposition~\ref{rw22:inverse}]
\emph{Step 1. The estimate.} Since $\mathcal T(EH)=D_{\PlanePoint}H$ and $H(0)=\alpha$, we have
\[
 \gamma_L:=2\nu[\mathcal T d+(d(0)+\alpha)\PlanePoint]
          =2\nu\mathcal Pu-\nu D_{\PlanePoint}H .
\]
By Lemma~\ref{rw22:drift} for $\mathcal Pu_t$ and $\mathcal Pu$ and by Lemmas~\ref{rw22:scalar}, \ref{rw22:interior} and~\ref{rw22:radial}, we get
\begin{align*}
 &\nu^{-1/2}\|A_s((\gamma_L)_t)\|_{L^2}
 +\sqrt\nu\|B_s(\gamma_L)\|_{L^2}+\|I_s(\gamma_L)\|_{L^\infty}
 \\&\qquad\lesssim \nu M+\nu\|H\|_{L^\infty H^3}
 +\nu^{3/2}\|H\|_{L^2H^4}+\sqrt\nu\|D_{\PlanePoint}^2H_t\|_{L^2L^2}\lesssim\mathcal R ,
\end{align*}
where we used $w|\Omega D_{\PlanePoint}^3H|\le r^{1-s}|D_{\PlanePoint}^4H|$ and $H_t|_{\partial D}=0$. Applying \eqref{egc:heat} to $P\eta=\gamma_L+f$ with
$\gamma_L|_{t=0}=0$, we obtain \eqref{rw22:estimate}.

\emph{Step 2. Construction for smooth sources.}
Suppose first that $f$ and $q$ are smooth and vanish on a time interval containing $0$. We solve the heat equation for $H$ in \eqref{egc:Hu}. For $u$, we project onto the first Dirichlet eigenfunctions of the Laplacian and take the inner product of the projected equation with $-\Delta u$. By the positivity of $S$, its $L^2$ boundedness
from \eqref{egc:scale} and \eqref{egc:ordinary}, we get a solution in
$H^1_tL^2\cap L^2_tH^2$ with zero initial value, and the same bound applies
to its time derivatives. Let $S_3g=\int_0^1 t^3g(t\PlanePoint)\,dt$. By Fubini's theorem and the substitution $y=st$, we have
\[
 SS_3g=\int_0^1\int_0^t y^3 t^{-3}g(y\PlanePoint)\,dy\,dt
       =\tfrac12\int_0^1 (y-y^3)g(y\PlanePoint)\,dy=\tfrac12(S-S_3)g .
\]
Since the dilation operators commute, we get
\[
 (I+2S)(I-2S_3)=I+2(S-S_3)-4SS_3=I .
\]
For a multi-index $\beta$, by \eqref{egc:scale} with weight exponent zero, we have
\[
 \partial_{\PlanePoint}^\beta S_3g=\int_0^1 t^{3+|\beta|}(\partial_{\PlanePoint}^\beta g)(t\PlanePoint)\,dt,\qquad
 \|\partial_{\PlanePoint}^\beta S_3g\|_2\le(3+|\beta|)^{-1}\|\partial_{\PlanePoint}^\beta g\|_2 .
\]
Thus, $(I+2S)^{-1}=I-2S_3$ is bounded on each $H^j(D)$, and the Dirichlet elliptic
regularity for $\nu\Delta\partial_t^k u=(I-2S_3)\partial_t^k(u_t-G_0)$
gives the spatial regularity for each $k$. We then set $\alpha_t=q-4\nu u(0)$ and
solve $P\eta=f+2\nu\mathcal Pu-\nu D_{\PlanePoint}H$ with homogeneous wall values.

\emph{Step 3. Compatibility.}
It remains to verify that the functions $H,u$ agree with those generated
by $\eta,\alpha$. Let $p=\alpha W-2\PlanePoint\cdot\eta-H$ and
$e=\operatorname{div}\eta+\alpha+EH/2-u$. By
$\PlanePoint\cdot\mathcal Pu=u-Wu(0)$ and $\operatorname{div}\mathcal Pu=S\Delta u+2u(0)$, we have
\begin{align*}
 Pp&=\alpha_tW+4\nu\alpha-2\PlanePoint\cdot f-4\nu(u-Wu(0))
           +2\nu EH+4\nu\operatorname{div}\eta-PH\\
    &=4\nu e,\\
 Pe&=\operatorname{div}f+2\nu S\Delta u+4\nu u(0)-\nu\Delta H
          +\alpha_t+\tfrac12 E(PH)-\nu\Delta H-Pu\\
    &=2\nu S\Delta u-2\nu\Delta H
          +\operatorname{div}f+Wq-E(\PlanePoint\cdot f)-Pu=0 ,
\end{align*}
where we used $1+EW/2=W$. At $r=1$, the wall conditions on $H,u,\eta$ give
$\operatorname{div}\eta=\PlanePoint\cdot\partial_r\eta$ and
$\partial_rp=-2\alpha-2\PlanePoint\cdot\partial_r\eta-\partial_rH$, so that
\[
 Pp=4\nu e,\qquad Pe=0,\qquad p|_{\partial D}=0,\quad
              e|_{\partial D}=-\partial_rp/2 .
\]
Let $z=e+Ep/2$. Then $z$ and $p$ have zero boundary and initial data, and by
$\Delta E-E\Delta=2\Delta$, we get
\[
 Pp=4\nu z-2\nu Ep,\qquad Pz=2\nu Ez-\nu E^2p-\nu\Delta p.
\]
Since both $p$ and $z$ have zero trace, we have, for real fields (taking real parts for complex fields),
\begin{align*}
 (Ep,p)&=-\|p\|_2^2,\qquad (Ez,z)=-\|z\|_2^2,\\
 -(E^2p,z)&=(Ep,Ez)+2(Ep,z),\qquad -(\Delta p,z)=(D_{\PlanePoint}p,D_{\PlanePoint}z).
\end{align*}
Taking the $L^2$ inner products of the two equations with $Kp$ and $z$ and adding them, we get
\begin{align*}
 \tfrac12\tfrac d{dt}(K\|p\|_2^2+\|z\|_2^2)
     +\nu(K\|D_{\PlanePoint}p\|_2^2+\|D_{\PlanePoint}z\|_2^2)
 &=\nu[4K(z,p)+2K\|p\|_2^2-2\|z\|_2^2]\\
 &\quad+\nu[(Ep,Ez)+2(Ep,z)+(D_{\PlanePoint}p,D_{\PlanePoint}z)] .
\end{align*}
By $|\PlanePoint|\le1$ and Young's inequality, the last line is bounded by
$\nu(\|D_{\PlanePoint}z\|_2^2/2+3\|D_{\PlanePoint}p\|_2^2+\|z\|_2^2)$.
Taking $K\ge 6$ and using the Cauchy--Schwarz inequality for $(z,p)$, we obtain
\[
 \frac{d}{dt}(K\|p\|_2^2+\|z\|_2^2)
 +\nu(K\|D_{\PlanePoint}p\|_2^2+\|D_{\PlanePoint}z\|_2^2)
 \le C_K\nu(K\|p\|_2^2+\|z\|_2^2).
\]
By Gronwall's inequality and the zero initial values, we have $p=z=0$ and therefore $e=0$. Thus, the reconstructed functions satisfy \eqref{egc:linear}. The uniqueness follows from \eqref{rw22:estimate} for the difference of two solutions.

\emph{Step 4. Completion.} In the fixed-point argument below, the inverse is applied to sources that are continuous in
$I_s$ for $f$ and in the scalar norm for $q$ and that vanish at the initial time.
We approximate such sources by smooth ones in these continuous norms
and in the three integral norms of $\mathcal R$. Let $\rho_h$ vanish on $[0,h]$, be equal to one for $t\ge2h$, and satisfy
$|\rho_h'|\le C/h$. By $f(t)=\int_0^t f'(y)\,dy$ in $A_s$, we have
\[
 \int_h^{2h} A_s(\rho_h'f)^2\,dt
 \le \frac{C}{h^2}\int_h^{2h}t\int_0^t A_s(f'(y))^2\,dy\,dt
 \le C\int_0^{2h}A_s(f'(y))^2\,dy\longrightarrow0 .
\]
The error in the $I_s$ supremum tends to zero by continuity. We extend in time by
reflection, mollify, and use a rotation-invariant spatial mollifier near the
axis, whose weighted $L^2$ bounds follow from the same annular argument.
Away from the axis, the ordinary extension from the disk and rotation averaging give a
bounded smoothing that commutes with angular derivatives.

For the resulting smooth solutions let $\delta$ denote differences of two approximants. The scalar equation and the center bound give
\begin{align*}
 \|(\delta\alpha)_t\|_{L^2_t}
 &\lesssim \|\delta q\|_{L^2_t}
      +\nu\|\delta\eta\|_{L^2_t H^3}+\nu\|\delta\alpha\|_{L^2_t},\\
 \|(\delta\alpha)_t\|_{L^\infty_t}
 &\lesssim \|\delta q\|_{L^\infty_t}
      +\nu\|\delta\eta\|_{L^\infty_t H^3}+\nu\|\delta\alpha\|_{L^\infty_t}.
\end{align*}
For $b=(\delta\eta)_t$, the wall trace is zero and $\int_D D_{\PlanePoint}b=0$. Integrating along rays as in Step~1 of Lemma~\ref{rw04:displacement} and applying \eqref{egc:scale} give
\[
 |\operatorname{div}b(t,0)|+A_s(\mathcal T\operatorname{div}b)
 \lesssim A_s(D_{\PlanePoint}^2 b).
\]
Thus differentiation of \eqref{egc:linear} gives
\[
 \|A_s(b_t)\|_{L^2_t}
 \lesssim\|A_s((\delta f)_t)\|_{L^2_t}
 +\nu\|A_s(D_{\PlanePoint}^2 b)\|_{L^2_t}
 +\nu\|(\delta\alpha)_t\|_{L^2_t}\longrightarrow0 .
\]
In particular, the displacement and its first time derivative converge, together with their rotations, in $C_t H_w^3$ and $C_t H_w^1$, respectively. This follows either from the interpolation in Lemma~\ref{rw22:trace} or directly from the supremum terms in \eqref{rw22:estimate} and \eqref{engnl:mean-embedding}. All linear terms therefore pass to the limit. The initial traces agree with those of the approximants, including $\eta_t(0)=0$ and $\alpha_t(0)=0$. For nonzero smooth compatible $f(0)$, the same
estimate follows from Step~1 with the initial trace $P\eta|_{t=0}=f(0)$.
For an existing energy solution the approximation is given in
Lemma~\ref{rw22:density} below. For the local construction, this trace is removed by the reference
function below.
\end{proof}

\subsection{Nonlinear coordinates and restart in physical time}\label{egc:restart}

Let $m=P_0u_h$ on a compact physical time interval, with
$m\in C_t C_{\PhysicalPoint}^4\cap C_t^1C_{\PhysicalPoint}^2$ and $m|_{\partial D}=0$.
By Lemma~\ref{rw23:smooth}, these bounds hold on compact subintervals of $(0,\infty)$ on which the strong solution exists. Since $\CoordinateMap$ is independent of $z$ and
$u_h^\sharp=CU_h$, we have
\[
 m(t,\CoordinateMap(t,\PlanePoint))=C v,\qquad
 \partial_t=a\partial_\tau,\qquad
 aB\gamma=\nu B[\mathcal T g+(g(0)-2/a)\PlanePoint].
\]
Multiplying the first and the third equations in~\eqref{engnl:gauge} by $a$, we get
\begin{equation}\label{egc:physical}
 \eta_t-\nu G:D_{\PlanePoint}^2\eta=\nu B[\mathcal Tg+(g(0)-2/a)\PlanePoint]-m(t,\PlanePoint-\eta),
 \qquad a_t=4\nu-2\nu a g(0).
\end{equation}
For $1/2<a<2$, the energy of this system defined with $\partial_t$ and the original energy $E_1$ defined with
$\partial_\tau$ are equivalent. In this formulation, $m$ is evaluated at the original physical time. We equip $Z=(\eta,\alpha)$ with the norm
\[
 \|Z\|_{\mathcal E}=E_1+\nu^{-1}\|\alpha_t\|_\infty+
 \nu^{-1/2}\|\alpha_t\|_2
\]
with zero wall trace for $\eta$, and with the continuous traces described below. This is a complete space. Indeed for $b=\eta,\eta_t$ and $j=3,1$, respectively, \eqref{engnl:mean-embedding} gives
\[
 \|(b,\Omega b)\|_{H_w^j}
 \lesssim \|b\|_2+\|(1,w\Omega)D_{\PlanePoint}^j b\|_2.
\]
For $b=\eta_t$ the first term is controlled by the last by the wall condition. Consequently a Cauchy sequence has uniform limits in the trace spaces. Its spatial and temporal derivatives in the integral norms agree distributionally with the derivatives of these limits.
We measure the sources $f\in C_t I_s$ and $q\in C_t$ by
\[
 \|(f,q)\|_{\mathcal F}=\mathcal R/\nu+\nu^{-1}\|q\|_\infty .
\]
By the scalar linear equation and
$|d(0)|\lesssim\|\eta\|_{H^3}$, the two added solution terms are bounded by
$C\|(f,q)\|_{\mathcal F}$. Therefore, the solution operator for zero initial data is bounded from $\mathcal F$ to $\mathcal E$, uniformly on the sources that vanish initially.

\begin{lemma}[Time traces of the coordinate]\label{rw22:trace}
Let $I=(t_0,t_1)$ be bounded. Suppose that
$m\in C(\bar I;C_{\PhysicalPoint}^4)\cap C^1(\bar I;C_{\PhysicalPoint}^2)$
vanishes on the wall and that $(\eta,\alpha)$ solves \eqref{egc:physical}
on $I$ with zero wall trace for $\eta$ and sufficiently small $E_1(I)$.
The supremum norms here are essential suprema over $I$.
Write $H_w^j$ for the space of functions whose weighted Cartesian derivatives
of order at most $j$ are square integrable. Then, on the closed interval $\bar I$,
\[
 (\eta,\Omega\eta)\in C_t H_w^3,\qquad
 (\eta_t,\Omega\eta_t)\in C_t H_w^1,\qquad a,a_t\in C_t .
\]
The endpoint values satisfy the first wall compatibility condition of \eqref{egc:physical}.
\end{lemma}
\begin{proof}
\emph{Step 1. The displacement.}
By Lemma~\ref{rw04:coeff}, we have $(\eta,\Omega\eta)\in H_t^1 H_w^2\cap L_t^2H_w^4$. We first prove the interpolation trace bound
\[
 H_t^1L_w^2\cap L_t^2 H_w^2\hookrightarrow C_t H_w^1 .
\]
The $H_t^1L_w^2$ bound gives traces in $L_w^2$ at both endpoints.
We reflect the function across these endpoints, cut it off in time and multiply it by
a radial interior cutoff. Extending the result $Z$ by zero in space, we have
\[
 f=(\partial_t-\Delta+1)Z\in L^2_t L_w^2,\qquad
 Z(t)=\int_{-\infty}^t e^{-(t-y)}K_{t-y}*f(y)\,dy .
\]
Let $f_j\to f$ in $L_t^2L_w^2$ be smooth approximants. By the dual Gaussian
estimate in the proof of Lemma~\ref{rw22:heat}, the fixed-time Gaussian bound and
$e^{-t}\mathbf 1_{t>0}\in L^2_t$, we have
\[
 \sup_t\|Z_j-Z_k\|_{H_w^1}\le C\|f_j-f_k\|_{L_t^2L_w^2} .
\]
Thus, the smooth functions $Z_j$ converge
uniformly in $H_w^1$ on the reflected interval. On the outer annulus,
the unweighted trace theorem applies, since the weight is
bounded above and below there. Applying this embedding to each second derivative of $\eta$ and $\Omega\eta$, we obtain the first pair of time traces.

\emph{Step 2. The time derivative and the amplitude.}
Write $K=D_{\PlanePoint}\eta$, $R=\mathcal T g+(g(0)-2/a)\PlanePoint$.
By Step~1, $K$ is continuous in $H^2(D)$, hence $g(0)$ is continuous.
The scalar equation first gives $a_t\in L^\infty(I)$ and then
$a\in C^1(\bar I)$. By \eqref{engnl:mean-embedding} and the wall
condition,
\[
 \sup_I\big(\mathcal C(K)+\mathcal C(D_{\PlanePoint}K)+\mathcal C(R)\big)
 \lesssim E_1(I),\qquad
 L:=A_s(K_t)+A_s(D_{\PlanePoint}K_t)+|a_t|\in L^2(I).
\]
For $b\in H_w^1$, the bound $b\in H^1((0,1);L^2_\theta)$ gives a
trace at $r=0$. Since $r^{-1}\partial_\theta b\in L^2(dr\,d\theta)$,
each nonconstant angular Fourier coefficient of this trace is zero.
Thus center evaluation is a bounded scalar functional on $H_w^1$.
It commutes with the weak time derivative of $K\in H^1(I;H_w^1)$.
Since $\int_D K_t=0$ by the wall condition, the center estimate of
Lemma~\ref{rw04:displacement} and \eqref{egc:scale} give
\begin{align*}
 |g_t(0)|&\lesssim |K_t(0)|\lesssim \|wD_{\PlanePoint}K_t\|_2,\\
 A_s(R_t)&\lesssim A_s(D_{\PlanePoint}g_t)+|g_t(0)|+|a_t|\lesssim L .
\end{align*}
In the last bound we used $g=g(K)$ and $A_s(cu)\lesssim\mathcal C(c)A_s(u)$.
With $\CoordinateMap=\PlanePoint-\eta$, the weak derivative of
\eqref{egc:physical} is
\begin{align*}
 \eta_{tt}
 &=\nu\big(G_t:D_{\PlanePoint}^2\eta+G:D_{\PlanePoint}^2\eta_t+B_tR+BR_t\big)\\
 &\quad -m_t(t,\CoordinateMap)+(D_{\PhysicalPoint}m)(t,\CoordinateMap)\eta_t .
\end{align*}
Thus $A_s(\eta_{tt})\lesssim\nu L+C_m(1+A_s(\eta_t))\in L^2(I)$.
Step~1 applied to $(\eta_t,\Omega\eta_t)$ gives continuity in $H_w^1$.
The wall trace is continuous in this norm.

\emph{Step 3. The wall compatibility.}
The map $\eta\mapsto G:D_{\PlanePoint}^2\eta+B R$ is continuous in $I_s$
under the traces of Step~1 and $a\in C(\bar I)$. Indeed, its first
derivatives involve at most $D_{\PlanePoint}^2K$ under the integral in
$\mathcal T$, controlled by \eqref{egc:scale}. Thus the displacement
equation holds in $I_s$ at both endpoints. Taking its wall trace and using
$m(t,\CoordinateMap)|_{\partial D}=\eta_t|_{\partial D}=0$ gives
\[
 \left.G:D_{\PlanePoint}^2\eta+B[\mathcal T g+(g(0)-2/a)\PlanePoint]\right|_{\partial D}=0 .
\]
For the physical crossflow $m=P_0u_h$, we have
$\operatorname{div}m=0$. At identity initial coordinates, this gives
\[
 \eta_t(0)=-m(0),\qquad a_t(0)=0,\qquad
 g_t(0,\PlanePoint)=2\operatorname{div}\eta_t(0,\PlanePoint)=0 .
\]
For a solution smooth up to the initial corner,
differentiating~\eqref{egc:physical} there would give
$0=\eta_{tt}(0)|_{\partial D}=-\nu\Delta m(0)|_{\partial D}$.
The energy construction uses only the first compatibility identity.
\end{proof}

We denote the left-hand side of the linearized pair by $\mathcal L Z$. The
nonlinear right-hand side of \eqref{egc:physical} splits into $\mathcal N(Z)$
and $\mathcal M(Z)=(-m(t,\PlanePoint-\eta),0)$. Let $K=D_{\PlanePoint}\eta$ and $A=(I-K)^{-1}$. By
$A-I=K+K^2 A$, we have
\[
 e_g:=\operatorname{tr}(AA^{\mathsf T})-2-2d
 =2\operatorname{tr}(K^2A)+|KA|_{\rm HS}^2 .
\]
Thus, $e_g$ is quadratic in $K$ near zero. Subtracting \eqref{egc:linear} from~\eqref{egc:physical} and using
$2-2/a=2\alpha-2\alpha^2/a$, we get
\begin{align*}
 \mathcal N_\eta={}&\nu(G-I):D_{\PlanePoint}^2\eta+(B-I)\gamma_L
 +\nu B[\mathcal T e_g+(e_g(0)-2\alpha^2/a)\PlanePoint],\\
 \mathcal N_\alpha={}&-4\nu\alpha d(0)-2\nu a e_g(0).
\end{align*}

\begin{lemma}[Lipschitz estimates for the two nonlinear sources]\label{rw22:lip}
On an interval of length $h$, suppose that $\|Z_i\|_{\mathcal E}\le k\ll1$ for $i=1,2$. Let $\Delta Z=Z_1-Z_2$, and assume that the values and the first time derivatives agree at the left endpoint. Then
\begin{align*}
 \|\mathcal N(Z_1)-\mathcal N(Z_2)\|_{\mathcal F}&\le Ck\|\Delta Z\|_{\mathcal E},\\
 \|\mathcal M(Z_1)-\mathcal M(Z_2)\|_{\mathcal F}&\le C_{\nu,m}(\sqrt h+h)\|\Delta Z\|_{\mathcal E}.
\end{align*}
The first inequality also holds without the matching of the traces.
\end{lemma}
\begin{proof}
\emph{Step 1. The source $\mathcal N$.} Let $K=D_{\PlanePoint}\eta$. The factors $G-I$ and $B-I$ vanish to first order and
$e_g$ vanishes to second order in $K$. The products of top spatial order in
$D_{\PlanePoint}^2\mathcal N_\eta$ are
\[
 \nu K D_{\PlanePoint}^3K,\qquad \nu D_{\PlanePoint}K\, D_{\PlanePoint}^2K,\qquad \nu(D_{\PlanePoint}K)^3,
\]
multiplied
by bounded smooth functions. By \eqref{engnl:mean-embedding} and the definition of $\mathcal E$, we have
\[
 \|\mathcal C(K)+\mathcal C(D_{\PlanePoint}K)\|_{L^\infty_t}\lesssim k,\quad
 \|w(1,\Omega)D_{\PlanePoint}^3K\|_{L^2_tL^2}\lesssim k/\sqrt\nu,\quad
 \|w(1,\Omega)D_{\PlanePoint}^jK\|_{L^\infty_tL^2}\lesssim k\ (j\le2) .
\]
The time derivative of $\mathcal N_\eta$ gives the products $K_tD_{\PlanePoint}K$ and $KD_{\PlanePoint}K_t$, which satisfy
\[
 \|w(1,\Omega)(K_tD_{\PlanePoint}K)\|_{L^2_tL^2}+\|w(1,\Omega)(KD_{\PlanePoint}K_t)\|_{L^2_tL^2}\le C\sqrt\nu k^2 .
\]
The dilation estimate \eqref{egc:scale} applies inside $\mathcal T$, and the terms at the center
are bounded by $|K_t(0)|\lesssim\|wD_{\PlanePoint}^2\eta_t\|_2$ from Section~\ref{engnl:section}.
For the difference estimate let $Z_\lambda=Z_2+\lambda\Delta Z$,
$0\le\lambda\le1$. Write $K=D_{\PlanePoint}\eta_\lambda$ and
$U=D_{\PlanePoint}(\eta_1-\eta_2)$. For the quadratic function $e_g=e_g(K)$, differentiation on this segment gives
\[
 \partial_\lambda e_g=e_g'(K)U,\quad
 \partial_\lambda\partial_t e_g=e_g''(K)[U,K_t]+e_g'(K)U_t,\quad
 |e_g'(K)|\lesssim |K| .
\]
Since $H^1_\theta$ is an algebra, the product bounds of Step~2 of Lemma~\ref{rw04:displacement} apply with one factor replaced by its variation. In particular, writing $R_\eta=\partial_\lambda\mathcal N_\eta(Z_\lambda)$ and $R_\alpha=\partial_\lambda\mathcal N_\alpha(Z_\lambda)$, we get
\begin{align*}
 \|I_s(R_\eta)\|_\infty+\|R_\alpha\|_\infty
 &\lesssim\nu k\|\Delta Z\|_{\mathcal E},\\
 \|B_s(R_\eta)\|_2+\|R_\alpha\|_2
 &\lesssim\sqrt\nu k\|\Delta Z\|_{\mathcal E},\\
 \|A_s(\partial_tR_\eta)\|_2
 &\lesssim\nu^{3/2}k\|\Delta Z\|_{\mathcal E}.
\end{align*}
The scalar factors here use $\|\alpha_t\|_2\le\sqrt\nu k$ directly from the norm, since the two inputs need not solve the amplitude equation. Integration in $\lambda$ proves the first inequality.

\emph{Step 2. The source $\mathcal M$.} Let $\CoordinateMap_i=\PlanePoint-\eta_i$, $\CoordinateMap_\theta=(1-\theta)\CoordinateMap_2+\theta \CoordinateMap_1$
and $U=\eta_1-\eta_2$. By the convexity of $D$, we have $\CoordinateMap_\theta\in D$, and the difference
of the displacement components equals $CU$, where
\[
 C(t,\PlanePoint)=\int_0^1 D_{\PhysicalPoint}m(t,\CoordinateMap_\theta(t,\PlanePoint))\,d\theta .
\]
For $C_\theta=D_{\PhysicalPoint}m(t,\CoordinateMap_\theta)$, by the chain rule, we have
\begin{align*}
 D_{\PlanePoint}C_\theta&=D_{\PhysicalPoint}^2m(t,\CoordinateMap_\theta)D_{\PlanePoint}\CoordinateMap_\theta,\\
 D_{\PlanePoint}^2 C_\theta&=D_{\PhysicalPoint}^3m(t,\CoordinateMap_\theta)[D_{\PlanePoint}\CoordinateMap_\theta,D_{\PlanePoint}\CoordinateMap_\theta]
                         +D_{\PhysicalPoint}^2m(t,\CoordinateMap_\theta)D_{\PlanePoint}^2\CoordinateMap_\theta,\\
 \partial_t C_\theta&=D_{\PhysicalPoint}m_t(t,\CoordinateMap_\theta)+D_{\PhysicalPoint}^2m(t,\CoordinateMap_\theta)\partial_t\CoordinateMap_\theta .
\end{align*}
By the product rule, we have
\[
 D_{\PlanePoint}^2(CU)=(D_{\PlanePoint}^2 C)U+2(D_{\PlanePoint} C)(D_{\PlanePoint} U)+C D_{\PlanePoint}^2 U,\qquad
 \partial_t(CU)=C_tU+CU_t ,
\]
where the second term in the first identity is symmetrized. After one rotation, $m$ is differentiated
at most four times in space and $m_t$ at most twice. The factors containing at most $D_{\PlanePoint}^2\eta_i$ and the factor $U$ are bounded in
$L^\infty_r H^1_\theta$ by Lemma~\ref{rw04:coeff}, and
$\partial_t\CoordinateMap_\theta$ and its rotation are bounded in $L^2_w$.
Thus, for fixed $\nu$ and $m$, we obtain
\begin{align*}
 \|B_s(CU)\|_{L^2_t}+\|A_s(\partial_t(CU))\|_{L^2_t}
   &\le C_{\nu,m}\sqrt h\,\|\Delta Z\|_{\mathcal E},\\
 \sup_t I_s(CU)&\le C_{\nu,m}\sup_t I_s(U)
   \le C_{\nu,m}h\sup_t I_s(U_t)
   \le C_{\nu,m}h\,\|\Delta Z\|_{\mathcal E},
\end{align*}
where the second line uses $U=0$ at the left endpoint, the formula for $D_{\PlanePoint}C_\theta$ and the $L^\infty_rH^1_\theta$
bounds on $D_{\PlanePoint}\CoordinateMap_\theta$ and $D_{\PlanePoint}^2\CoordinateMap_\theta$. This completes the proof of the lemma.
\end{proof}

\begin{proposition}[Local coordinates and finite-endpoint restart]\label{rw22:restart}
Let $m\in C_t C_{\PhysicalPoint}^4\cap C_t^1C_{\PhysicalPoint}^2$ satisfy $m|_{\partial D}=0$. There exists a universal constant $k_*>0$ with the following properties. Starting from the identity, \eqref{egc:physical} admits unique local small-energy coordinates if $\|m(0)\|_{H^2}\le k_*\nu$. Suppose that $m$ is defined across a finite positive endpoint $t_1$. A solution on $[0,t_1)$ with
$\sup_{0<T<t_1}\|Z\|_{\mathcal E([0,T])}\le k_*$
can be continued locally across $t_1$ for this physical flow. The corresponding map fixes the circle and is a diffeomorphism. The time of extension may depend on $\nu$ and $m$.
\end{proposition}
\begin{proof}
\emph{Step 1. The contraction.}
Let $C_{\mathcal L}$ be the norm of the inverse for zero initial data given by Proposition~\ref{rw22:inverse}. We choose a reference function $Z^a$ with the prescribed value and first time derivative at the initial time $t_0$ and with zero displacement on the wall. We require in addition $A_s(\partial_t^2\eta^a)\in L_t^2$ for this reference function. Then $\mathcal L Z^a\in\mathcal F$ by \eqref{egc:scale} and the center bound for $D_{\PlanePoint}\partial_t\eta^a$. On the closed space of corrections $z$ with $z(t_0)=z_t(t_0)=0$, we define
\[
 \mathcal F_a(z)=\mathcal L^{-1}
 \big[\mathcal N(Z^a+z)+\mathcal M(Z^a+z)-\mathcal L Z^a\big].
\]
Since the first trace solves the equation, the source at $z=0$ vanishes at the initial endpoint. By the continuity of the supremum traces and the absolute continuity of the integral norms, we have $\|\mathcal F_a(0)\|_{\mathcal E}\to0$ as $h\downarrow0$. We take first $k$ and then $h$ small enough so that
\[
 C_{\mathcal L}\big(Ck+C_{\nu,m}(\sqrt h+h)\big)\le\tfrac12,
 \qquad \|\mathcal F_a(0)\|_{\mathcal E}\le k/4 .
\]
For every such correction, the source vanishes at $t_0$, so that
$\partial_t\mathcal F_a(z)(t_0)=0$. By Lemma~\ref{rw22:lip},
if $\|Z^a\|_{\mathcal E}\le k/2$ and $\|z\|_{\mathcal E}\le k/2$, then
\[
 \|\mathcal F_a(z)\|_{\mathcal E}\le k/4+\tfrac12\|z\|_{\mathcal E}\le k/2 .
\]
Similarly, $\|\mathcal F_a(z_1)-\mathcal F_a(z_2)\|_{\mathcal E}\le\frac12\|z_1-z_2\|_{\mathcal E}$, so that $\mathcal F_a$ is a contraction and has a unique fixed point in this ball. We take $k$
small enough so that $\|D_{\PlanePoint}\eta\|_\infty\le1/2$ and $|a-1|<1/2$. Along the line segment
between two points of the disk, we have
\[
 |\CoordinateMap(\PlanePoint)-\CoordinateMap(\PlanePoint')|\ge(1-\|D_{\PlanePoint}\eta\|_\infty)|\PlanePoint-\PlanePoint'| .
\]
By the inverse function theorem, $\CoordinateMap$ is locally invertible. Since $\CoordinateMap$ fixes
the circle, its degree at every interior point is one. Therefore, its image covers
the disk, and $\CoordinateMap$ is a diffeomorphism.

\emph{Step 2. The initial time.} At $t_0=0$, let $m_0=m(0,\cdot)$. We use the Dirichlet heat flow to define
\[
 \eta^a(t)=-\int_0^t e^{\nu s\Delta_D}m_0\,ds,\qquad \alpha^a=0 .
\]
Then $\eta^a|_{\partial D}=0$, $P\eta^a=-m_0$, and
$(\eta_t^a(0),\alpha_t^a(0))=(-m_0,0)$, as prescribed by~\eqref{egc:physical}.
Since $m_0|_{\partial D}=0$, applying~\eqref{egc:heat} with the time-independent
forcing, we get, for $0<h\le1$,
\[
 \|Z^a\|_{\mathcal E([0,h])}
 \le C\nu^{-1} I_s(m_0)+C\nu^{-1/2}\sqrt h\,B_s(m_0),
 \qquad I_s(m_0)\le C\|m_0\|_{H^2}.
\]
Here the last bound uses $w|\Omega D_{\PhysicalPoint}m_0|\le r^{1-s}|D_{\PhysicalPoint}^2m_0|$,
and $B_s(m_0)<\infty$ by $m_0\in C^4$.
The heat estimate and the proof of Lemma~\ref{rw22:trace}
give the continuous traces of this reference function. In addition,
\[
 \|A_s(\eta^a_{tt})\|_{L^2(0,h)}
 =\nu\|A_s(\Delta\eta^a_t)\|_{L^2(0,h)}
 \lesssim\sqrt\nu\, I_s(m_0)
\]
by the first heat estimate with initial value $-m_0$.

\emph{Step 3. A finite endpoint.} By monotone convergence the integral
bounds hold on $(0,t_1)$. Lemma~\ref{rw22:trace} supplies the endpoint
traces, the equation there and $A_s(\eta_{tt})\in L^2(0,t_1)$.
We define
\begin{align*}
 Z^a(t_1+y)&=3Z(t_1-y)-2Z(t_1-2y),\\
 Z^a(t_1)&=(3-2)Z(t_1),\qquad
 \partial_t Z^a(t_1)=(-3+4)\partial_tZ(t_1).
\end{align*}
Let $2h<t_1$. For $d=0,1$ and also for $d=2$ in the displacement component, the derivative $D_{\PlanePoint}^j\partial_t^dZ^a$ is a linear combination of the two reflected values of $D_{\PlanePoint}^j\partial_t^dZ$, and we have, for $c=1,2$,
\[
 \int_0^h\|D_{\PlanePoint}^j\partial_t^d Z(t_1-cy)\|^2\,dy
 =\frac1c\int_{t_1-ch}^{t_1}\|D_{\PlanePoint}^j\partial_t^d Z(s)\|^2\,ds.
\]
The same formula holds with the weights and the angular derivatives in the energy.
It bounds the integral terms of $\mathcal E$ and also
$\partial_t^2\eta^a$ in $L^2_tL_w^2$ with one rotation, as needed for
$\partial_t(\mathcal L Z^a)_\eta$. These quantities tend to zero as
$h\downarrow0$, and the nonintegral terms are bounded by a fixed multiple
of the old trace norms. The matching values of $Z^a$ and $\partial_tZ^a$ give
\[
 (\mathcal N(Z^a)+\mathcal M(Z^a)-\mathcal L Z^a)(t_1)=0\qquad\text{in }I_s\times\mathbb R .
\]
Therefore, the two pieces of the final solution join together with their first time
derivatives and satisfy~\eqref{egc:physical} in the sense of distributions across $t_1$. We take $k_*$ small enough so that the trace norm in either construction is at most $k/4$. By Step~1, we obtain the local coordinates at the initial time and the continuation across $t_1$.

Finally, any two small solutions with the same left endpoint values have the same first derivatives there by \eqref{egc:physical} and Lemma~\ref{rw22:trace}. Their difference therefore satisfies
\[
 \|\Delta Z\|_{\mathcal E}
 \le C_{\mathcal L}\big(Ck+C_{\nu,m}(\sqrt h+h)\big)
                    \|\Delta Z\|_{\mathcal E}.
\]
Here we use the linear estimate for an existing solution and the difference bounds of Lemma~\ref{rw22:lip}. Taking $h$ as in Step~1 proves uniqueness on this interval. Iteration proves uniqueness on every common interval of smallness.
\end{proof}

\begin{lemma}[Approximation of energy coordinates]\label{rw22:density}
The a priori estimate \eqref{rw22:estimate} extends to the energy
solutions specified in Proposition~\ref{rw22:inverse}.
Suppose the physical flow is smooth on $[0,T]$ and the small
coordinates of Proposition~\ref{rw22:restart} start from
$\CoordinateMap(0)=\mathrm{id}$, $a(0)=1$. Then \eqref{eng:needed}
holds for the transformed nonzero modes on this interval with
$F=S_c+S_m+Q$.
\end{lemma}
\begin{proof}
\emph{Step 1. Extension and smoothing.} Let $Z=(\eta,\alpha)$ on $[0,T]$. We extend $Z$ across the endpoints
before smoothing. At the identity initial data, we take $Z(-t)=-Z(t)$, and
at the positive endpoint, we use, for $0<h<T/2$,
\[
 Z(T+h)=3Z(T-h)-2Z(T-2h),\qquad
 Z(T+)=Z(T),\quad Z_t(T+)=Z_t(T).
\]
We convolve in time with an even mollifier. Since the value and first
derivative match at each join, the second time derivative of the
extended displacement has no singular part. Thus the mollifications
converge also in the norm $\|A_s(\partial_t^2\eta)\|_{L^2_t}$.
For each fixed time mollification the displacement and all its time
derivatives, together with their rotations, are continuous in $H_w^4$
and vanish on the wall. We then smooth in space as in the proof of
Proposition~\ref{rw22:inverse}.
By oddness, the resulting pair $(\widetilde\eta_j,\alpha_j)$ retains the zero
initial value, and the matched traces at $T$ give convergence
up to $T$ in the continuous norms of Lemma~\ref{rw22:trace}.

\emph{Step 2. The wall condition.} Let $\mathcal H_D b$ denote the harmonic
extension of a boundary value $b$ on the circle, and set
\[
 b_j=\widetilde\eta_j|_{\partial D},\qquad
 \eta_j=\widetilde\eta_j-\mathcal H_D b_j,\qquad
 Z_j=(\eta_j,\alpha_j).
\]
For a fixed time mollification, the collar trace theorem gives
$\partial_t^i(1,\partial_\theta)b_j\to0$ in $C_tH^{7/2}(\partial D)$,
$0\le i\le2$, as the spatial smoothing radius tends to zero. To estimate
the correction, write $\mathcal H_D b=\sum_n b_n r^{|n|}e^{in\theta}$.
Each Cartesian derivative of order $k\le4$ kills the terms $|n|<k$.
The remaining modes have angular orders $\pm(|n|-k)$, of multiplicity
at most two. Since $w^2r=1$, Parseval's identity gives
\[
 \|wD_{\PlanePoint}^k\mathcal H_D b\|_2^2
 \lesssim\sum_{|n|\ge k}\frac{(1+|n|)^{2k}|b_n|^2}{2(|n|-k)+1}
 \lesssim\|b\|_{H^{7/2}(\partial D)}^2 .
\]
Using $\Omega\mathcal H_D b=\mathcal H_D\partial_\theta b$, we get
\[
 \|(1,\Omega)\mathcal H_D b\|_{H_w^4}
 \lesssim\|(1,\partial_\theta)b\|_{H^{7/2}(\partial D)} .
\]
Taking the spatial radius sufficiently small at each stage of the
time approximation yields a diagonal sequence with
\[
 \|Z_j-Z\|_{\mathcal E([0,T])}
 +\|A_s(\partial_t^2(\eta_j-\eta))\|_{L^2_t}\longrightarrow0 .
\]
For the linear equation put $(f_j,q_j)=\mathcal L Z_j$. Then
$f_j(0)=\partial_t\eta_j(0)$ vanishes on the wall. Applying
\eqref{egc:scale} to the derivatives of $\mathcal T\operatorname{div}(\eta_j-\eta)$
and using the center estimate of Step~1 in Lemma~\ref{rw04:displacement},
we obtain, for fixed $\nu,T$,
\[
 \mathcal R(f_j-f,q_j-q)
 \lesssim_{\nu,T}\|Z_j-Z\|_{\mathcal E}
 +\|A_s(\partial_t^2(\eta_j-\eta))\|_{L^2_t}\longrightarrow0 .
\]
Passing to the limit in \eqref{rw22:estimate} preserves its uniform
constant. This applies also in coordinate time, since
$\eta_{\tau\tau}=a^{-2}\eta_{tt}-a^{-3}a_t\eta_t$.

For the nonzero modes we use the approximation in physical time.
The maps $\CoordinateMap_j=\PlanePoint-\eta_j$ fix the circle and converge in $C_t C^1_{\PlanePoint}$
to the small coordinate map. By Step~1 of the proof of Proposition~\ref{rw22:restart}, they are diffeomorphisms for all
sufficiently large $j$. Since
$a_j^{-1}\partial_t a_j\to a^{-1}\partial_t a$ uniformly,
we can compare \eqref{seriesII:coef-size} at the same physical times. In particular,
\begin{align*}
 \partial_{\tau_j}\eta_j-\partial_\tau\eta
 &=a_j^{-1}\partial_t(\eta_j-\eta)
   +(a_j^{-1}-a^{-1})\partial_t\eta,\\
 e_{\tau_j(T)}(\eta_j,a_j)
 &=e_{\tau(T)}(\eta,a)+o(1)
 \le C_0 E_1(\tau(T))+o(1)
\end{align*}
for fixed $\nu,T$, by the coefficient bound in the proof of Proposition~\ref{eng:linear}. We take the original energy radius strictly below the admissible one.

\emph{Step 3. Passage to the limit.} We pull back the smooth physical velocity and pressure by $\CoordinateMap_j$.
The Piola identity preserves the divergence, and the wall values of $\CoordinateMap_j$
preserve the no-slip condition. For the second spatial derivatives and the first time
derivative in the equation, the highest coordinate derivatives satisfy
\[
 \|(1,w\Omega)D_{\PlanePoint}^3(\eta_j-\eta)\|_{C_tL^2}
 +\|(1,w\Omega)D_{\PlanePoint}\partial_t(\eta_j-\eta)\|_{C_tL^2}\to0 .
\]
All axial derivatives fall on the smooth physical fields. By the product
rule and the convergence in Step~2, at the same physical time we have
\[
 V_j\to V\ \text{in } C_tH^2\cap L^2_tH^3,\qquad
 \partial_tV_j\to\partial_tV\ \text{in } L^2_tH^1 .
\]
We use the entire left side of \eqref{rw04:nonzero}, including the
pressure term, as the source $\mathfrak r_j$ in
Proposition~\ref{seriesII:main}. This avoids imposing
\eqref{engnl:gauge} on the approximants. Its initial condition is unchanged because $\CoordinateMap_j(0)=\mathrm{id}$ and $a_j(0)=1$. The force has zero axial mean since every coefficient is independent of $z$ and the pulled-back pressure is projected by $P_{\ne}$. The principal coefficients
converge in $C_tH^2$ and $\partial_{\tau_j}=a_j^{-1}\partial_t$.
Thus $\mathfrak r_j\to S_c+S_m+Q$ in $L^2_tH^1$. By the slice estimate
in Lemma~\ref{rw04:init},
\[
 \|F\|_{\ForcingSpace}\lesssim\|F\|_{H^1},\qquad
 \|V_j-V\|_{\VelocitySpace}\lesssim\|V_j-V\|_{H^2},\qquad
 \|\nabla(V_j-V)\|_{\VelocitySpace}\lesssim\|V_j-V\|_{H^3}.
\]
Finally $\tau_j(t)=\int_0^t a_j(s)\,ds\to\tau(t)$ uniformly and
$d\tau_j=a_j\,dt$, so the exponential weights and time integrals
converge as well.
Passing to the limit in \eqref{evol:estimate} gives \eqref{eng:needed} with the limiting force $S_c+S_m+Q$. Lemma~\ref{rw04:products} applies to these limiting coordinates, which satisfy \eqref{engnl:gauge}.
\end{proof}

\section[Fixed-domain estimates]{Analytic estimates on the fixed pipe}\label{engaux:sec}
We collect the analytic estimates on the fixed pipe. Let $D$ be the unit disk, and let $\mathcal O=D$ or
$\mathcal O=D\times(\mathbb R/(2\pi/\ell _0)\mathbb Z)$. Here $\nabla^j$ denotes the tensor of all Cartesian derivatives of order $j$ on $\mathcal O$. The trace in $H^1_0(\mathcal O)$ is taken on the circular
wall. For fixed derivative orders and exponents the linear spatial estimates
depend only on the domain and are uniform under restrictions of the axial
Fourier support. Constants in the nonlinear initial value problem may also depend on
the viscosity and the size of the initial datum as indicated below.

\subsection{Scalar estimates and the pressure}
\begin{lemma}[Scalar Laplacians on the fixed domain]\label{rw23:scalar}
For $q\in H^m(\mathcal O)$, $m\ge0$ an integer, the solution of $\Delta\varphi=q$ with zero Dirichlet trace satisfies
$\|\varphi\|_{H^{m+2}}\le C_m\|q\|_{H^m}$. The same bound holds under the homogeneous
Neumann condition, provided that $\int q=\int\varphi=0$. On the disk, if
$\partial_n\varphi=g$ and $\int_Dq=\int_{\partial D}g$, then, for $j=0,1$,
\begin{equation}\label{rw23:neumann}
 \|\varphi\|_{H^{j+2}}\le C\left(\|q\|_{H^j}
       +\|g\|_{H^{j+1/2}(\partial D)}+\|\varphi\|_2\right).
\end{equation}
\end{lemma}
\begin{proof}
\emph{Step 1. The a priori bound.} Let $\varphi$ be smooth, let $n$ be the outward normal, and let
$F=\Re(\Delta\varphi\,\nabla\bar\varphi-\nabla^2\varphi\,\nabla\bar\varphi)$.
By $\operatorname{div}\nabla^2\varphi=\nabla\Delta\varphi$, we have
\begin{align*}
 \operatorname{div}F
   &=|\Delta\varphi|^2-|\nabla^2\varphi|^2,\\
 F\cdot n&=\Re\bigl(\Delta\varphi\,\partial_n\bar\varphi
                  -\nabla^2\varphi(n,\nabla\bar\varphi)\bigr).
\end{align*}
For homogeneous Neumann data, let $e$ be a unit tangent and $D_e=e\cdot\nabla$. Then
\[
 0=e(\partial_n\varphi)=\nabla^2\varphi(e,n)+(D_e n)\cdot\nabla_{\tan}\varphi,
\]
so that $F\cdot n=\mathrm{II}(\nabla_{\tan}\varphi,\nabla_{\tan}\bar\varphi)\ge0$, where $\mathrm{II}$ denotes the second fundamental form of the wall, with
$D_{e_\theta}n=e_\theta$ and $D_{e_3}n=0$.
If $\varphi=0$ at $r=1$, then $\nabla\varphi=n\partial_r\varphi$
and $(\Delta\varphi-\partial_r^2\varphi)|_{r=1}=\partial_r\varphi$, so that $F\cdot n=|\partial_r\varphi|^2\ge0$.
Integrating $\operatorname{div}F$ over $\mathcal O$ and using the Poincar\'e inequality for functions with zero trace or zero mean, we get
\[
 \|\nabla^2\varphi\|_2^2\le\|\Delta\varphi\|_2^2,\qquad
 \|\nabla\varphi\|_2^2=-\Re(\Delta\varphi,\varphi)
 \le C\|q\|_2\|\nabla\varphi\|_2 .
\]

\emph{Step 2. Existence.} Let $q\in L^2$, with zero mean in the Neumann case, and let
$-\Delta e_j=\lambda_j e_j$ in the chosen
Dirichlet or mean-zero Neumann space. Since the embedding of the form
domain is compact, there is an orthonormal basis of eigenfunctions with $\lambda_j>0$.
Rotations and axial translations commute with the form, so we choose
joint Fourier modes in each finite-dimensional eigenspace. In angular
order $n$, the separation of variables gives the regular radial series
$r^{|n|}\sum_{k\ge0}a_kr^{2k}$, since the second radial solution, including the logarithmic solution at $n=0$, has
infinite Dirichlet energy. Thus, the eigenfunctions are smooth, and
the finite sums $\varphi_M=-\sum_{j=1}^M(q,e_j)e_j/\lambda_j$
satisfy the bound of Step~1. For $M>N$, we have
\[
 \|\varphi_M-\varphi_N\|_{H^2}^2
 \le C\|\Delta(\varphi_M-\varphi_N)\|_2^2
 =C\sum_{j=N+1}^{M}|(q,e_j)|^2\longrightarrow0
 \quad(N\to\infty).
\]
The limit solves $\Delta\varphi=q$ with the prescribed boundary condition.

\emph{Step 3. Higher derivatives for homogeneous data.}
Suppose the assertion holds at order $m-1$, $m\ge1$. Let $U_h$ be a rotation
or an axial translation and $\delta_h=(U_h-I)/h$. Since $U_h$ preserves the
boundary condition and the mean, we have
\[
 \Delta\delta_h\varphi=\delta_h q,\qquad
 \|\delta_h\varphi\|_{H^{m+1}}\le C_m\|\delta_hq\|_{H^{m-1}}
 \le C_m'\|q\|_{H^m}.
\]
Passing to the weak limit bounds $\partial_\theta\varphi$ and
$\partial_z\varphi$ in $H^{m+1}$. On $r>1/2$ the only remaining derivative is
\[
 \partial_r^{m+2}\varphi
 =\partial_r^m(q-r^{-1}\partial_r\varphi-r^{-2}\partial_\theta^2\varphi
                       -\partial_z^2\varphi).
\]
Its $L^2$ norm is bounded by $C_m\|q\|_{H^m}$ by the tangential estimates
and the induction hypothesis. We omit the axial terms on the disk.
For a smooth cutoff $\zeta$ supported in $r<3/4$ and equal to one on
$r\le1/2$, the Cartesian Plancherel identity gives
\begin{align*}
 \|\nabla^{m+2}(\zeta\varphi)\|_2
 &=\|\nabla^m(\zeta q+2\nabla\zeta\cdot\nabla\varphi+\varphi\Delta\zeta)\|_2\\
 &\le C_m(\|q\|_{H^m}+\|\varphi\|_{H^{m+1}}).
\end{align*}
This proves the induction without imposing any trace condition on $q$.

\emph{Step 4. Inhomogeneous Neumann data.} On the disk, let $d=1-r$ and $p_n=(1+n^2)^{1/2}$,
let $\chi$ be a smooth function equal to one near zero and vanishing for $d\ge1/4$,
and let
\[
 Q=-d\chi(d)\sum_n e^{-p_nd}g_n e^{in\theta},
\]
which satisfies $\partial_r Q=g$ at $r=1$. Let $p=p_n\ge1$. For $a+b\le j+2$, by the change of variables $y=pd$, we have
\begin{align*}
 \int_0^{1/4}|n|^{2a}|\partial_d^b(d e^{-pd})|^2\,dd
 &\le p^{2a+2b-3}\int_0^\infty
            |\partial_y^b(y e^{-y})|^2\,dy
 \le C_b p^{2j+1}.
\end{align*}
When a derivative falls on $\chi$, the order of the remaining normal derivative decreases. Summing over $n$ by Parseval's identity, we obtain
\[
 \|Q\|_{H^{j+2}}^2\le C\sum_n p_n^{2j+1}|g_n|^2\le C\|g\|_{H^{j+1/2}(\partial D)}^2 .
\]
Let $w=\varphi-Q$, $f=q-\Delta Q$ and $w_D=|D|^{-1}\int_D w$. Since
$\partial_n w=0$ and $\int_D f=\int_D q-\int_{\partial D}g=0$,
the homogeneous estimate for $w-w_D$ gives
\[
 \|w\|_{H^{j+2}}\le C\|f\|_{H^j}+|D|^{1/2}|w_D|
 \le C\big(\|q\|_{H^j}+\|Q\|_{H^{j+2}}+\|\varphi\|_2\big),
 \qquad j=0,1 .
\]
Adding $Q$ gives \eqref{rw23:neumann}.
\end{proof}

\begin{lemma}[A right inverse of divergence]\label{rw23:div}
Every $q\in L^2(\mathcal O)$ with zero mean has a lift
$Rq\in H^1_0(\mathcal O)$, depending linearly on $q$, such that
$\operatorname{div}Rq=q$ and $\|Rq\|_{H^1}\le C\|q\|_2$.
In particular,
\begin{equation}\label{engaux:nec}
 \|p-\bar p\|_2\le C\|\nabla p\|_{H^{-1}} .
\end{equation}
Moreover, every continuous functional on $H^1_0$ that vanishes on its
solenoidal subspace is a pressure gradient.
\end{lemma}
\begin{proof}
\emph{Step 1. The tangential trace.} Let $\Delta\varphi=q$ with zero normal derivative and zero mean.
By Lemma~\ref{rw23:scalar}, $v_0=\nabla\varphi$ satisfies
$\|v_0\|_{H^1}\le C\|q\|_2$ and has zero normal trace. Let $g$ be its tangential trace, and let $p=(1+n^2+l^2)^{1/2}$. We first prove the collar trace estimate
\[
 \sum_{n,l}p|g_{n,l}|^2\le C\|v_0\|_{H^1}^2 .
\]
Let $b(r)$ be one Fourier coefficient, and let
$\zeta(r)=\chi(1-r)$ with the cutoff $\chi$ of the proof of Lemma~\ref{rw23:scalar}. Since $\zeta(3/4)=0$ and $\zeta(1)=1$, we have
\[
 p|b(1)|^2=p\int_{3/4}^1
       \big(\zeta'|b|^2+2\zeta\Re(b'\bar b)\big)\,dr
 \le C\int_{3/4}^1\big(|b'|^2+p^2|b|^2\big)r\,dr .
\]
Summing over $n,l$ by Parseval's identity and using that the cylindrical frame has
bounded derivatives on the collar, we obtain the trace estimate. Applying the same inequality to $E\cdot n$ and
its angular derivative on the disk, we also get
$\|E\cdot n\|_{H^{j+1/2}(\partial D)}\le
 C\|E\|_{H^{j+1}(D)}$ for $j=0,1$.

\emph{Step 2. The lift.} Let $d=1-r$. With the mode factors $e^{in\theta+ilz}$ understood, we define on the collar
\[
 K_3=d\chi(d)\sum e^{-pd}g_{\theta,n,l},\qquad
 K_\theta=-d\chi(d)\sum e^{-pd}g_{3,n,l},\qquad K_r=0 .
\]
On the wall, $K=0$ and
$\partial_r(d\chi e^{-pd})=-1$, which give
\begin{align*}
 (\operatorname{curl}K)_r|_{r=1}
  &=(r^{-1}\partial_\theta K_3-\partial_zK_\theta)|_{r=1}=0,\\
 (\operatorname{curl}K)_\theta|_{r=1}
  &=-\partial_rK_3|_{r=1}=g_\theta,\qquad
 (\operatorname{curl}K)_3|_{r=1}=r^{-1}\partial_r(rK_\theta)|_{r=1}=g_3 .
\end{align*}
As in the proof of Lemma~\ref{rw23:scalar} with $j=0$ and
$|n|,|l|\le p$, we have $\|K\|_{H^2}^2\le C\sum_{n,l}p|g_{n,l}|^2$.
Thus, $Rq=v_0-\operatorname{curl}K$ satisfies
\[
 \operatorname{Tr}Rq=0,\qquad
 \operatorname{div}Rq=\Delta\varphi=q,\qquad
 \|Rq\|_{H^1}\le C\|q\|_2 .
\]
On the disk, we set $l=g_3=0$ and keep only $K_3$.

\emph{Step 3. The pressure.} Taking $q=p-\bar p$, where
$\bar p$ is the mean of $p$, we get
\[
 \|q\|_2^2=-\langle\nabla p,Rq\rangle
 \le \|\nabla p\|_{H^{-1}}\|Rq\|_{H^1}\le C\|\nabla p\|_{H^{-1}}\|q\|_2 ,
\]
which proves \eqref{engaux:nec}. Finally, if $\mathcal F$ vanishes on solenoidal test fields, then
$\mathcal F(v)=\mathcal F(R\operatorname{div}v)$, since $v-R\operatorname{div}v$ is solenoidal.
By the Riesz representation theorem on the mean-zero subspace of $L^2$, we have
$\mathcal F(v)=-\int p\,\operatorname{div}\bar v$ with
$\|p\|_2\le C\|\mathcal F\|_{H^{-1}}$.
\end{proof}

\subsection{The Stokes domain and higher regularity}
Let $H$ be the $L^2$ closure of the smooth solenoidal fields with zero
normal trace, let $V=H\cap H^1_0$, and let $\mathbb P$ be the orthogonal projection
onto $H$. To see that $V$ is dense in $H$, we extend a solenoidal field $u$ with zero
normal trace by zero across the wall. Its distributional divergence vanishes,
since the extension can only add the normal trace as a surface distribution.
For $0<a<1$, let
\[
 u^{a}_h(\PhysicalPoint,z)=a u_h(\PhysicalPoint/a,z),\qquad u^{a}_3(\PhysicalPoint,z)=u_3(\PhysicalPoint/a,z).
\]
Then $\operatorname{div}u^a=(\operatorname{div}u)(\PhysicalPoint/a,z)=0$,
$\operatorname{supp}u^a\subset\{|\PhysicalPoint|\le a\}$ and $u^a\to u$ in $L^2$.
The convolution with a mollifier that is periodic in $z$ and has radius less than
$(1-a)/2$ preserves the divergence and gives test fields vanishing near the wall.
On the disk, the same construction uses only the horizontal components.
In particular, a field in $H^1_0$ with zero distributional divergence lies in $V$.
We denote by $A$ the positive self-adjoint operator associated with
the closed form $\int\nabla v:\nabla\bar w$ on $V$, and by $D(A)$ its operator domain.
On the pipe, axial translations preserve $H$, $V$ and the form.
Consequently every axial Fourier projection $Q$ commutes with $\mathbb P$,
and for $v\in D(A)$, $\psi\in V$,
\[
 (\nabla Qv,\nabla\psi)=(\nabla v,\nabla Q\psi)=(QAv,\psi).
\]
Thus $Qv\in D(A)$ and $AQv=QAv$. On the range of $P_0$ the form splits
into the disk Stokes form on the horizontal components and the scalar
Dirichlet form on the axial component, both multiplied by the axial period.

\begin{lemma}[Stokes estimates on the disk and the pipe]\label{engaux:stokes}
With the pressure normalized by $\int p_S=0$, we have
\begin{gather*}
 D(A)=H^2\cap H^1_0\cap H,\qquad D(A^{1/2})=V,\qquad
 \|A^{1/2}v\|_2=\|\nabla v\|_2,\\
 Av=-\Delta v+\nabla p_S=-\mathbb P\Delta v,\qquad
 \|v\|_{H^2}+\|\nabla p_S\|_2\le C\|Av\|_2 .
\end{gather*}
More generally the weak Stokes problem with arbitrary force $f\in L^2$
has $\|v\|_{H^2}+\|\nabla p\|_2\le C\|f\|_2$.
\end{lemma}
\begin{proof}
For $f\in L^2$, since the form is coercive, there is a unique variational solution $v\in V$ with
$(\nabla v,\nabla\psi)=(f,\psi)$ for $\psi\in V$.
Testing with $v$, we get $\|v\|_{H^1}\le C\|f\|_2$. By
Lemma~\ref{rw23:div}, there is a mean-zero pressure $p$ with
$-\Delta v+\nabla p=f$ and $\|p\|_2\le C\|f\|_2$.

\emph{Step 1. The tangential derivatives.} Let $T=\partial_z$ or $T=\partial_\theta-J$, where $J$ rotates the
horizontal velocity by a right angle. The corresponding unitary groups
preserve $V$ and the form. Let $D_h=(e^{hT}-I)/h$. Taking
$D_h^*D_hv$ as the test function and using $\|D_h^*w\|_2\le C\|w\|_{H^1}$, we get
\[
 \|\nabla D_hv\|_2^2=(f,D_h^*D_hv)\le C\|f\|_2\|D_hv\|_{H^1}.
\]
By the Poincar\'e inequality and the weak compactness of the difference quotients, we obtain $\|Tv\|_{H^1}\le C\|f\|_2$.
Let $D_h^s$ be the scalar difference quotient under the same translation or
rotation. For every smooth $\psi\in H^1_0$, we have
\begin{align*}
 \nabla D_h^sp &=D_h f+\Delta D_h v,\\
 |\langle\nabla D_h^s p,\psi\rangle|
 &\le \|f\|_2\|D_h^*\psi\|_2
        +\|\nabla D_hv\|_2\|\nabla\psi\|_2
 \le C\|f\|_2\|\psi\|_{H^1},
\end{align*}
where we used $\nabla\partial_\theta p=(\partial_\theta-J)\nabla p$ and the
corresponding identity for the finite differences. Since
$\int D_h^sp=0$, \eqref{engaux:nec} bounds $\|D_h^sp\|_2$ independently of $h$.

\emph{Step 2. The normal derivatives near the wall.} On $r>1/3$, let $L_\tau=r^{-2}\partial_\theta^2+\partial_z^2$ and
$D_c=\partial_r^2+r^{-1}\partial_r+L_\tau$. By Step~1, we have
$\partial_\theta v_i,\partial_z v_i\in H^1$ in the cylindrical frame
and $r^{-1}\partial_\theta p,\partial_zp\in L^2$. The differentiated
divergence condition and the three components of $-\Delta v+\nabla p=f$ give, in this order,
\begin{align*}
 \partial_r^2 v_r
  &=r^{-2}(v_r+\partial_\theta v_\theta)
    -r^{-1}(\partial_r v_r+\partial_\theta\partial_r v_\theta)
    -\partial_z\partial_r v_3,\\
 \partial_r p
  &=f_r+D_c v_r-r^{-2}v_r-2r^{-2}\partial_\theta v_\theta,\\
 \partial_r^2v_\theta
  &=-f_\theta+r^{-1}\partial_\theta p
   -(r^{-1}\partial_r+L_\tau)v_\theta
   +r^{-2}v_\theta-2r^{-2}\partial_\theta v_r,\\
 \partial_r^2 v_3
  &=-f_3+\partial_z p-(r^{-1}\partial_r+L_\tau)v_3 .
\end{align*}
In the second line, we use the value of $\partial_r^2v_r$ given by the first line. The remaining terms on the right-hand sides are bounded by Step~1 or contain at most one derivative of $v$, so that the four left-hand sides are bounded by
$C\|f\|_2$ in $L^2$ on the collar.

\emph{Step 3. The interior estimate.} In the interior, we have $\Delta p=\operatorname{div}f$. On
$\mathbb R^2\times\mathbb T$, let $p_1=\Delta^{-1}\operatorname{div}(\zeta_1 f)$,
where $\zeta_1$ is smooth, supported in $r<1$ and equal to one on $r<3/4$.
Here the inverse is taken modulo constants. More precisely, first truncate the
multiplier to $|(\xi,l)|>\varepsilon$ and subtract the mean on $r<3/4$.
The gradients converge in $L^2$ by Plancherel and the normalized functions
converge in $H^1$ on bounded cylinders by Poincar\'e's inequality.
By Plancherel's identity, we have
$\|\nabla p_1\|_2\le\|\zeta_1 f\|_2$. We normalize $p_1$ to have zero mean on $r<3/4$. Let $\zeta$ be supported there and equal to one on $r<2/3$. The function $h=p-p_1$ satisfies $\Delta h=0$ on $r<3/4$. For small $\varepsilon>0$, its mollification $h_\varepsilon$ is harmonic near $\operatorname{supp}\zeta$. Testing with $\zeta^2h_\varepsilon$, we get
\[
 \|\zeta\nabla h_\varepsilon\|_2^2
 =-2\Re\int \zeta\overline{h_\varepsilon}\nabla\zeta\cdot\nabla h_\varepsilon
 \le 2\|h_\varepsilon\nabla\zeta\|_2\|\zeta\nabla h_\varepsilon\|_2 .
\]
By weak compactness, the $L^2$ estimate for $p$ and the Poincar\'e inequality for $p_1$,
\[
 \|\zeta\nabla h\|_2\le 2\|h\nabla\zeta\|_2\le C\|f\|_2 .
\]
Let $\eta$ be a cutoff supported in $r<2/3$ and equal to one on $r<1/2$.
Then
\[
 \|\nabla^2(\eta v)\|_2=\|\Delta(\eta v)\|_2
 \le \|\eta(\nabla p-f)\|_2
       +2\|\nabla\eta\cdot\nabla v\|_2+\|v\Delta\eta\|_2
 \le C\|f\|_2 .
\]
On the disk, we omit the axial
direction and use $\mathbb R^2$ for the interior construction.
Taking $f=Av$, we get $D(A)\subset H^2\cap V$. Conversely, integrating
by parts for $v\in H^2\cap V$, we get $Av=-\mathbb P\Delta v$. The
spectral representation of the closed form gives the assertions on
$A^{1/2}$.
\end{proof}

\begin{lemma}[Higher stationary Stokes estimates]\label{rw23:high}
If $f\in H^m$, $m\ge0$ an integer, the weak solution of
$-\Delta v+\nabla p=f$, $\operatorname{div}v=0$, $v|_{\partial\mathcal O}=0$,
$\int p=0$, satisfies
\[
 \|v\|_{H^{m+2}}+\|p\|_{H^{m+1}}\le C_m\|f\|_{H^m}.
\]
No boundary condition on $f$ is required.
\end{lemma}
\begin{proof}
Since axial translations and transverse rotations commute with the Stokes system, we can apply Lemma~\ref{engaux:stokes} to the tangential difference quotients of order at most $m$, whose forces have $L^2$ norm at most $C_m\|f\|_{H^m}$. On a fixed collar, this bounds the velocity
derivatives of total order $m+2$ with at most two normal indices and
the pressure derivatives of order $m+1$ with at most one normal index.

On $r>1/3$, let $N=\partial_r$, $T^\alpha=\partial_\theta^{\alpha_1}
\partial_z^{\alpha_2}$ and $v_\tau=(v_\theta,v_3)$. We argue by induction on the number $q$ of normal derivatives.
Let $3\le q\le m+2$ and $|\alpha|=m+2-q$. Differentiating
first the divergence identity, then the radial and the tangential
momentum equations, we get
\begin{align*}
 N^qT^\alpha v_r
 &=-r^{-1}\partial_\theta N^{q-1}T^\alpha v_\theta
     -\partial_z N^{q-1}T^\alpha v_3+R_1,\\
 N^{q-1}T^\alpha p
 &=N^qT^\alpha v_r+L_\tau N^{q-2}T^\alpha v_r+R_2,\\
 N^qT^\alpha v_\tau
 &=(r^{-1}\partial_\theta,\partial_z)N^{q-2}T^\alpha p
      -L_\tau N^{q-2}T^\alpha v_\tau+R_3 .
\end{align*}
Here the $R_i$ include the differentiated force in the momentum equations,
the lower-order terms of the cylindrical equations and the commutators
with $r^{-1}$ and $r^{-2}$. They satisfy
\[
 \sum_{i=1}^3\|R_i\|_{2,r>1/3}
 \le C_m\big(\|v\|_{H^{m+1}}+\|p\|_{H^m}+\|f\|_{H^m}\big)
 \le C_m'\|f\|_{H^m}
\]
by induction on $m$. Starting from the velocity terms with at most two
normal derivatives and the pressure terms with at most one, the three
lines give successively $N^q T^\alpha v_r$, $N^{q-1}T^\alpha p$
and $N^qT^\alpha v_\tau$, which completes the induction in $q$.

In the interior, we have $\|\nabla p_1\|_{H^m}\le C\|f\|_{H^m}$ by the
same multiplier as above. Applying the interior harmonic estimate to
successive derivatives on nested disks and using
$\|\nabla^{m+2}(\zeta v)\|_2\le C_m\|\nabla^m\Delta(\zeta v)\|_2$,
we obtain the Cartesian bounds across the axis. The tangential derivatives
are obtained as weak limits of difference quotients. The normal identities
hold distributionally on the open collar, with their right-hand sides in
$L^2$ up to the wall by the induction just proved.
\end{proof}

For the continuation in Lemma~\ref{rw18:real}, the same regularity
applies at any fixed real $l\ne0$. Use the auxiliary period $2\pi/|l|$
and extend a modal variational solution and its force by $e^{ilz}$.
In testing on this pipe only the $l$-th coefficient of the test field
contributes, so the full variational equation holds. The pressure has
the same mode by uniqueness after normalization. Repeated application
of Lemma~\ref{rw23:high} to the unprojected smooth lower-order terms
therefore makes every weak modal kernel vector smooth. This argument
requires no uniform bound in the auxiliary period.

\subsection{Heat flow and the Navier--Stokes initial value problem}
\begin{lemma}[The disk heat flow]\label{engaux:heat}
For the Dirichlet heat semigroup $S(t)=e^{t\Delta_D}$ on the disk and $p>2$, we have
\[
 \|S(t)f\|_{W^{1,\infty}(D)}
 \le C_p(1+t^{-1/2-1/p})e^{-c_D t}\|f\|_{L^p(D)},\qquad t>0 .
\]
\end{lemma}
\begin{proof}
Let $K_t(\PhysicalPoint)=(4\pi t)^{-1}e^{-|\PhysicalPoint|^2/(4t)}$, and extend $|f|$ by zero outside $D$.
Since the Dirichlet heat kernel is positive, the comparison on $r=1$ gives
$|S(t)f|\le K_t*|f|$. With $p'=p/(p-1)$, by Young's inequality, we have
\[
 \|S(t)f\|_\infty\le\|K_t\|_{p'}\|f\|_p
   =\|K_1\|_{p'}t^{-1/p}\|f\|_p .
\]

For smooth real data vanishing near the wall, let $v=S(t)f$ and
$H=t|\nabla v|^2+v^2$. By the heat equation and its boundary trace, we have
\begin{align*}
 (\partial_t-\Delta)H&=-|\nabla v|^2-2t|\nabla^2v|^2,\\
 v=v_t=v_{\theta\theta}&=0\quad(r=1),\qquad v_{rr}=-v_r,\\
 \partial_nH&=2t v_r v_{rr}=-2t|v_r|^2\quad(r=1).
\end{align*}
Taking the $L^2$ inner product with $(H-\|f\|_\infty^2)_+$, whose
boundary integral is nonpositive and whose initial value vanishes, we get
\[
 t\|\nabla S(t)f\|_\infty^2\le\|f\|_\infty^2 .
\]
For bounded data, this bound follows by smooth approximation, uniformly bounded and convergent in $L^2$,
and passage to distributional derivatives. The real and imaginary parts give
the bound for complex data.

For $0<t\le2$, by the semigroup property and the two bounds above, we have
\[
 \|\nabla S(t)f\|_\infty
 \le C(t/2)^{-1/2}\|S(t/2)f\|_\infty
 \le C_p t^{-1/2-1/p}\|f\|_p .
\]
For $t>2$, we use this bound and the bound of order zero at time one
with exponent $2$. If $\lambda_D>0$ denotes the first Dirichlet eigenvalue, then
\[
 \|S(t)f\|_{W^{1,\infty}}
 \le C\|S(t-1)f\|_2\le C e^{-\lambda_D(t-1)}\|f\|_2
 \le C_p e^{-\lambda_D t}\|f\|_p .
\]
Combining the two ranges of $t$, we complete the proof.
\end{proof}

We write $W=1-r^2$ and $v=u-We_3$. Projecting the equation with the prescribed
pressure gradient onto solenoidal fields, we get
\[
 v_t+\nu Av=N(v),\qquad
 N(v)=-\mathbb P\big((v\cdot\nabla)v+W\partial_zv+
                           (v_h\cdot\nabla W)e_3\big).
\]
Here the prescribed body force equals $-\nu\Delta(We_3)$ and cancels when the stationary equation is subtracted.

\begin{lemma}[Local energy and the initial form trace]\label{rw23:energy}
If $v_0\in V$, then the spectral Galerkin solutions on the fixed pipe
satisfy, for some $T=T(\nu,\|v_0\|_{H^1})>0$,
\[
 \sup_{t\le T}\|v_m(t)\|_{H^1}^2+
 \nu\int_0^T\|Av_m\|_2^2dt+\int_0^T\|\partial_t v_m\|_2^2dt
 \le C(\nu,\|v_0\|_{H^1}) .
\]
The limit has a continuous representative in $V$.
\end{lemma}
\begin{proof}
Let $P_m$ be the orthogonal projection onto the first $m$ Stokes eigenvectors.
Since axial translations preserve each Stokes eigenspace, we may choose eigenvectors of definite axial frequency.
We let $m$ tend to infinity through endpoints of complete eigenspaces.
Since $A$ commutes with complex conjugation, $P_m\overline v=\overline{P_m v}$.
Together with $N(\overline v)=\overline{N(v)}$, this ensures that the
Galerkin solutions with real initial data remain real.

\emph{Step 1. The uniform energy bound.} By the Sobolev embedding, interpolation and
Lemma~\ref{engaux:stokes}, we have
\[
 \|(v\cdot\nabla)v\|_2
 \le\|v\|_6\|\nabla v\|_3
 \le C\|\nabla v\|_2^{3/2}\|Av\|_2^{1/2}.
\]
Let $E_{m,1}=\|A^{1/2}v_m\|_2^2$ and $N_{m,2}=\|Av_m\|_2$.
The finite-dimensional system with the initial data $P_m v_0$ satisfies
\[
 \dot v_m+\nu Av_m=P_mN(v_m),\qquad
 \|P_mN(v_m)\|_2\le C(E_{m,1}^{3/4}N_{m,2}^{1/2}+E_{m,1}^{1/2}).
\]
Taking the $L^2$ inner product with $Av_m$ and using Young's inequality, we get
\begin{align*}
 \tfrac12E_{m,1}'+\nu N_{m,2}^2
  &\le CE_{m,1}^{3/4}N_{m,2}^{3/2}+CE_{m,1}^{1/2}N_{m,2}\\
  &\le \tfrac\nu2 N_{m,2}^2+C(\nu^{-3}E_{m,1}^3+\nu^{-1}E_{m,1}).
\end{align*}
With $U_m=1+E_{m,1}$, this gives $U_m'\le C_\nu U_m^3$, so that
\[
 U_m(t)^{-2}\ge U_m(0)^{-2}-2C_\nu t .
\]
We take $T>0$ small enough so that $2C_\nu T(1+\|\nabla v_0\|_2^2)^2\le1/2$. Then $U_m\le\sqrt2\,U_m(0)$ on $[0,T]$.
Integrating the energy inequality, we get a bound for $\nu\int_0^T N_{m,2}^2$ uniform in $m$, and the projected equation gives
\begin{align*}
 \int_0^T\|\dot v_m\|_2^2\,dt
 &\le 2\nu^2\int_0^T N_{m,2}^2\,dt
  + C\sup_{[0,T]}E_{m,1}^{3/2}\,T^{1/2}\|N_{m,2}\|_{L^2_t}
  + CT\sup_{[0,T]}E_{m,1} .
\end{align*}

\emph{Step 2. Compactness.} Let $\lambda_j$ denote the ordered Stokes eigenvalues.
For $k<m$ and $s,t\in[0,T]$, we have
\begin{align*}
 \|P_k(v_m(t)-v_m(s))\|_2
   &\le |t-s|^{1/2}\|\dot v_m\|_{L^2_tH},\\
 \int_0^T\|(I-P_k)v_m\|_V^2\,dt
   &=\int_0^T\sum_{j>k}\lambda_j|(v_m,e_j)|^2\,dt
   \le\lambda_{k+1}^{-1}\int_0^T N_{m,2}^2\,dt .
\end{align*}
Here and below, $\|w\|_V=\|A^{1/2}w\|_2$. The first bound gives the compactness
of the low coefficients in $C([0,T])$, and the second bound tends to zero as $k\to\infty$, uniformly in $m$.
Thus, a diagonal subsequence converges strongly in $L^2_tV$. In particular,
\[
 \|v_m\otimes v_m-v\otimes v\|_{L^1_tL^1(\mathcal O)}
 \le\big(\|v_m\|_{L^2_tH}+\|v\|_{L^2_tH}\big)
                          \|v_m-v\|_{L^2_tH}\longrightarrow0 .
\]
In the weak form of the convection term, $-\int(v_m\otimes v_m):\nabla\bar\psi$, we take
a fixed finite sum of Stokes eigenvectors as test field. These fields are
smooth by Lemma~\ref{rw23:high}, and $P_m\psi=\psi$ for large $m$.
By weak compactness, we have $v_t\in L^2_tH$ and $v\in L^2_tD(A)$. As in Step~1, we have $N(v)\in L^2_tH$, and by the density of the
finite sums, the equation holds in $H$ almost everywhere in time.
Set $F=-v_t+\nu\Delta v-(v\cdot\nabla)v-W\partial_zv
-(v_h\cdot\nabla W)e_3$. Then $F\in L^2_tL^2$ and $\mathbb PF=0$.
With the lift of Lemma~\ref{rw23:div}, define the mean-zero pressure by
\[
 (p(t),q)=-(F(t),Rq),\qquad q\in L^2,\quad \int_{\mathcal O}q=0 .
\]
This bounded linear map gives a measurable periodic pressure. Testing
with $q=\operatorname{div}\psi$ for $\psi\in H^1_0$ gives
$\nabla p=F$ and hence $p\in L^2_tH^1$.

\emph{Step 3. The time trace.} Let $Q_k=I-P_k$. Applying the form energy identity
to a finite spectral tail and letting its upper endpoint tend to infinity, we get
\[
 \sup_{t\le T}\|A^{1/2}Q_kv(t)\|_2^2
 \le \|A^{1/2}Q_kv_0\|_2^2+
 2\|Q_kAv\|_{L^2_tH}\|Q_kv_t\|_{L^2_tH}.
\]
Both terms tend to zero as $k\to\infty$. Thus, the continuous finite projections converge uniformly in $V$, and their limit is continuous in $V$ with initial value $v_0$.
For any $u\in L^2_tD(A)\cap H^1_tH$ with initial value in $V$ the same
argument gives, by integrating first for $P_ku$,
\[
 \tfrac12\big(\|\nabla u(t)\|_2^2-\|\nabla u(s)\|_2^2\big)
 =\int_s^t\Re(u_t,Au)\,dy,\qquad 0\le s\le t\le T .
\]
\end{proof}

\begin{lemma}[Strong solutions and continuation]\label{engaux:local}
For each fixed $\nu>0$, every solenoidal initial datum in $H^1_0$ on the fixed
pipe gives a unique local strong solution in
$C([0,T];V)\cap L^2(0,T;D(A))$ with time derivative in $L^2(0,T;H)$.
The solution can be continued past every finite time up to which its $H^1$ norm
is bounded. These assertions hold both for the full velocity and for the
perturbation of $We_3$. In particular, a finite endpoint $T_*$ with
$\int_0^{T_*}\|u(t)\|_\infty^2\,dt<\infty$ is a time of continuation.
\end{lemma}
\begin{proof}
\emph{Step 1. Existence and uniqueness.} The existence follows from Lemma~\ref{rw23:energy}. Let $v,w$ be two real solutions, and let $d=v-w$. The difference of the transport terms is
$((w+We_3)\cdot\nabla)d+(d\cdot\nabla)v+(d_h\cdot\nabla W)e_3$.
By the incompressibility, the zero trace on the wall and the axial periodicity, we have
\[
  \Re\int ((w+We_3)\cdot\nabla)d\cdot\bar d
   =\tfrac12\int (w+We_3)\cdot\nabla |d|^2=0.
\]
By H\"older's, Sobolev's and Young's inequalities, we get
\begin{align*}
 \tfrac12\tfrac{d}{dt}\|d\|_2^2+\nu\|\nabla d\|_2^2
 &\le \|\nabla v\|_3\|d\|_2\|d\|_6
      +\|\nabla W\|_\infty\|d\|_2^2\\
 &\le \tfrac\nu2\|\nabla d\|_2^2
       +C(1+\nu^{-1}\|\nabla v\|_3^2)\|d\|_2^2,\\
 \int_0^T\|\nabla v\|_3^2\,dt
 &\le C\|\nabla v\|_{L^\infty_tL^2}T^{1/2}\|Av\|_{L^2_tH}.
\end{align*}
Gronwall's inequality gives $d=0$ for equal initial data.
For complexified solutions the transport integral is bounded by
$\|w+We_3\|_\infty\|\nabla d\|_2\|d\|_2$.
Young's inequality and $w\in L^2_tH^2\subset L^2_tL^\infty$
give the same uniqueness conclusion.

\emph{Step 2. Continuation.} Suppose that $M=\sup_{[0,T_*)}\|v(t)\|_{H^1}<\infty$. We take
$T_0>0$ with $2C_\nu T_0(1+M^2)^2\le1/2$ as in Lemma~\ref{rw23:energy}.
For $t_0\in(\max\{0,T_*-T_0\},T_*)$, the solution with data $v(t_0)$ exists
up to the time $t_0+T_0>T_*$, and by uniqueness it equals $v$ on $[t_0,T_*)$.

For the last criterion, we take the $L^2$ inner product of the equation for the full velocity with $Au$. Let
$F_b=4\nu e_3$ be the fixed body force. Since $Au$ is solenoidal, we have
\begin{align*}
 \tfrac12\tfrac{d}{dt}\|\nabla u\|_2^2+\nu\|Au\|_2^2
 &=\Re(F_b-(u\cdot\nabla)u,Au)\\
 &\le\tfrac\nu2\|Au\|_2^2+
      \nu^{-1}\big(\|F_b\|_2^2+\|u\|_\infty^2\|\nabla u\|_2^2\big).
\end{align*}
By Gronwall's inequality, we obtain, for $t<T_*$,
\[
 \|\nabla u(t)\|_2^2\le
 \left(\|\nabla u(0)\|_2^2+2\nu^{-1}T_*\|F_b\|_2^2\right)
 \exp\left(2\nu^{-1}\int_0^{T_*}\|u(s)\|_\infty^2\,ds\right).
\]
By the Poincar\'e inequality, $u$ and $v=u-We_3$ are bounded in $H^1$,
so that the solution can be continued. The
criterion uses only the integral of the physical velocity over $[0,T_*)$,
and the restart takes place in physical time.
\end{proof}

The local energy estimate gives the continuity in $D(A^{1/2})=V$. For
the continuity in $D(A)=H^2\cap V$ at the initial time, we use the following
estimate for the inhomogeneous Stokes equation.

\begin{lemma}[Initial trace of a Stokes integral]\label{grad:stokes-initial-integral}
Let $S_\nu(t)=e^{-\nu tA}$, $0<\eta<1$, and suppose that
$g:[0,T]\to H$ satisfies
$[g]_\eta=\sup_{t\ne s}\|g(t)-g(s)\|_2/|t-s|^\eta<\infty$.
Then $J_g(t)=\int_0^t S_\nu(t-s)g(s)\,ds$ belongs to $D(A)$ for
$t>0$ and $\|A J_g(t)\|_2\to0$ as $t\downarrow0$.
\end{lemma}
\begin{proof}
On $\lambda\ge0$, we have $\lambda e^{-\nu h\lambda}\le(e\nu h)^{-1}$. For the constant endpoint value $g(t)$, integrating
on each Stokes eigenvector with eigenvalue $\lambda$, we get
$\int_0^t\lambda e^{-\nu(t-s)\lambda}\,ds=(1-e^{-\nu t\lambda})/\nu$.
Therefore, we have
\[
 AJ_g(t)=\int_0^t AS_\nu(t-s)[g(s)-g(t)]\,ds
                     +\nu^{-1}(I-S_\nu(t))g(t).
\]
This identity holds after projection onto the first $m$ eigenvectors. The
integral on the right converges in $H$, since its integrand has norm at most
$(e\nu)^{-1}[g]_\eta(t-s)^{\eta-1}$. Thus $P_mJ_g(t)\to J_g(t)$
and $AP_mJ_g(t)$ converges to the right-hand side. Closedness of $A$
gives $J_g(t)\in D(A)$ and the stated identity. Therefore,
\[
 \|AJ_g(t)\|_2\le \frac{[g]_\eta t^\eta}{e\nu\eta}
   +\nu^{-1}\|(I-S_\nu(t))g(0)\|_2
   +2\nu^{-1}\|g(t)-g(0)\|_2.
\]
All terms tend to zero by the strong continuity of $S_\nu$ on $H$ and the
continuity of $g$ at zero.
\end{proof}

\begin{lemma}[Continuity in the Stokes domain]\label{rw23:domaintrace}
For $v_0\in D(A)$, the local solution tends to $v_0$ in $D(A)$ as
$t\downarrow0$. On a sufficiently short interval, its nonlinearity is
H\"older continuous with values in $H$.
\end{lemma}
\begin{proof}
\emph{Step 1. The nonlinearity.} Let $e_j$ be the Stokes eigenvectors with eigenvalues $\lambda_j>0$, let
$\|A^\theta g\|_2^2=\sum_j\lambda_j^{2\theta}|(g,e_j)|^2$, and
let $3/4<a<\theta<1$. By the interpolation bound
$\|g\|_\infty\le C\|g\|_2^{1-a}\|g\|_{H^2}^a$, which holds since $2a>3/2$,
and Lemma~\ref{engaux:stokes}, the $L^\infty$ norm on the spectral band
$2^j\le A<2^{j+1}$ is bounded by $C2^{aj}\|g\|_2$ for $j\ge0$. Let $g_j$ be the corresponding spectral projection. By the Cauchy--Schwarz inequality, we get
\begin{align*}
 \sum_{j\ge0}\|g_j\|_\infty
 &\le C\bigg(\sum_{j\ge0}2^{-2(\theta-a)j}\bigg)^{1/2}
          \bigg(\sum_{j\ge0}2^{2\theta j}\|g_j\|_2^2\bigg)^{1/2}
  \le C_{a,\theta}\|A^\theta g\|_2.
\end{align*}
For $A<1$, the same bound follows from $\lambda_1>0$.
Together with $\|A^{1/2}g\|_2\le C\|A^\theta g\|_2$, this gives,
for $\|A^\theta v\|_2,\|A^\theta w\|_2\le R$,
\begin{align*}
 \|N(v)-N(w)\|_2
 &\le\|v-w\|_\infty\|\nabla v\|_2+\|w\|_\infty\|\nabla(v-w)\|_2
           +C\|v-w\|_{H^1}\\
 &\le C(1+R)\|A^\theta(v-w)\|_2 .
\end{align*}

\emph{Step 2. The mild solution.} Let $S_\nu(t)=e^{-\nu tA}$, let $H_\theta=D(A^\theta)$ with the norm
$\|A^\theta\cdot\|_2$, and define
\[
 (\mathcal M v)(t)=S_\nu(t)v_0+\int_0^t S_\nu(t-s)N(v(s))\,ds .
\]
Let $R=2(1+\|v_0\|_{H_\theta})$. On the closed ball of radius $R$
in $C([0,T];H_\theta)$, by $\|A^\theta S_\nu(t)\|\le (\theta/(e\nu t))^\theta$, the bound for $N$ and $N(0)=0$, we have
\begin{align*}
 \|\mathcal M v\|_{C_tH_\theta}
 &\le\|v_0\|_{H_\theta}
       + C_{\nu}(1+R)R\,T^{1-\theta}/(1-\theta),\\
 \|\mathcal M v-\mathcal M w\|_{C_tH_\theta}
 &\le C_{\nu}(1+R)T^{1-\theta}(1-\theta)^{-1}
                     \|v-w\|_{C_tH_\theta}.
\end{align*}
Taking $T$ small enough so that
$C_\nu(1+R)T^{1-\theta}/(1-\theta)\le1/2$, we obtain a unique fixed point.
Its forcing
belongs to $L^2_tH$. Taking the inner products of finite spectral projections of the linear equation with their Stokes images and passing to the limit, we get $v\in L^2_tD(A)$ and $v_t\in L^2_tH$. By Lemma~\ref{engaux:local}, $v$ is the strong solution.

\emph{Step 3. Continuity in $D(A)$.} For $0<\eta<1-\theta$, we have
$\|(S_\nu(h)-I)A^{-\eta}\|\le C_\nu h^\eta$.
Let $g=N(v)$ and $J_g(t)=\int_0^tS_\nu(t-s)g(s)\,ds$. By the semigroup law, we have
\[
 J_g(t+h)-J_g(t)=(S_\nu(h)-I)\int_0^t S_\nu(t-s)g(s)\,ds
                 +\int_t^{t+h}S_\nu(t+h-s)g(s)\,ds .
\]
In the first integral, we write
\[
 A^\theta(S_\nu(h)-I)S_\nu(t-s)
 =[(S_\nu(h)-I)A^{-\eta}]A^{\theta+\eta}S_\nu(t-s) .
\]
Therefore, the two terms are bounded in $H_\theta$, respectively, by
\[
 C_\nu h^\eta\|N(v)\|_{L^\infty_tH}
       \int_0^t(t-s)^{-\theta-\eta}ds,\qquad
 C_\nu h^{1-\theta}\|N(v)\|_{L^\infty_tH}.
\]
The increment of the free solution has norm at most $C_\nu h^\eta\|A^{\theta+\eta}v_0\|_2$.
Thus, $v$ is $\eta$-H\"older continuous with values in $D(A^\theta)$, and $g=N(v)$
is $\eta$-H\"older continuous with values in $H$. By Lemma~\ref{grad:stokes-initial-integral}, we obtain
\[
 \|A(v(t)-v_0)\|_2
 \le \|(S_\nu(t)-I)Av_0\|_2+\|AJ_g(t)\|_2\longrightarrow0 .
\]
By Lemma~\ref{engaux:stokes}, this gives the convergence in $H^2$.
\end{proof}

\begin{lemma}[Smoothing and compatibility at a positive restart]\label{rw23:smooth}
At each positive time of strong existence, the physical velocity and the
mean-zero periodic pressure are smooth up to the circular wall, and
all time derivatives of the velocity have zero wall trace.
In particular, data in $D(A)$ admit smooth restarts at positive times that converge
in $H^2$ to the initial value as the restart time decreases to zero.
\end{lemma}
\begin{proof}
\emph{Step 1. Analyticity for data in $D(A^\theta)$.} Fix $3/4<\theta<1$.
On any sector $|\arg z|<\alpha<\pi/2$, by $\Re z\ge |z|\cos\alpha$, we have
$\|A^\theta S_\nu(z)\|\le C_{\nu,\alpha}|z|^{-\theta}$. For data in $D(A^\theta)$,
the contraction along the segments $s=tz$, $0\le t\le1$,
therefore holds on a truncated sector, with an existence time that is uniform
for bounded data in $D(A^\theta)$. The iterates are holomorphic in the
interior, since the complexified nonlinearity is the sum of bounded
linear and bilinear maps. Their uniform convergence on compact
subsets gives the analyticity with values in $D(A^\theta)$.

\emph{Step 2. Analyticity for data in $V$.} We need a sector whose radius depends only on the norm in $V$ at its vertex. Fix an interior time $t_*>0$ and a restart time $t_0<t_*$. In the elapsed complex time, we equip the space of mild solutions with the norm
\[
 \sup_z\big(\|A^{1/2}v(z)\|_2+
        |z|^{\theta-1/2}\|A^\theta v(z)\|_2\big)
\]
on a truncated sector, taking holomorphic functions in its interior.
The free solution is bounded by $C_{\nu,\alpha}\|v(t_0)\|_V$. By
$\|v\cdot\nabla w\|_2\le C\|A^\theta v\|_2\|A^{1/2}w\|_2$,
the nonlinear source is bounded on a ball of radius $R$ by
$C_R(1+|z|^{1/2-\theta})$. For $\sigma=1/2,\theta$, by the change of variables $t=|z|u$, we have
\[
 \int_0^{|z|}(|z|-t)^{-\sigma}t^{1/2-\theta}dt
 =C_{\sigma,\theta}|z|^{3/2-\theta-\sigma}.
\]
Multiplying each component by its weight, we find that the
contraction constant is at most $C_{\nu,\alpha,R}T^{1-\theta}$ for $T\le1$.
Choose $R$ larger than twice the free bound and then $T$ so small
that this constant is below $1/2$. The integral map preserves the
ball since the nonlinear integral vanishes on the zero function.
The source is square integrable down to zero, since $2(\theta-1/2)<1$.
By the energy argument of Lemma~\ref{rw23:domaintrace}, we get a strong solution on the
real segment that attains $v(t_0)$ in $V$, and by uniqueness it equals $v$.
Since $v$ is continuous in $V$, the initial norms are bounded uniformly for $t_0$ in a
compact interval ending at $t_*$. We take $t_0$ close enough to
$t_*$ so that the uniform local sector contains $t_*-t_0$ in its interior.
Thus, $\partial_t^j v(t_*)\in D(A^\theta)$ for every $j$.

\emph{Step 3. Spatial regularity.} For fixed $t_*>0$, let $v_j=\partial_t^jv(t_*)$, let $e_k$ be
the Stokes eigenbasis, and set
\[
 B_j=\sum_{i=0}^j\binom ji(v_i\cdot\nabla)v_{j-i}
         +W\partial_zv_j+(v_{j,h}\cdot\nabla W)e_3 .
\]
Since $v_i\in D(A^\theta)\subset L^\infty\cap H^1$ for every $i$, we have $B_j\in L^2$.
Differentiating each scalar evolution equation at $t_*$, we get
\begin{align*}
 \nu\lambda_k(v_j,e_k)&=-(B_j+v_{j+1},e_k),\\
 \nu^2\sum_k\lambda_k^2|(v_j,e_k)|^2
 &\le\|B_j+v_{j+1}\|_2^2<\infty.
\end{align*}
Therefore, $v_j\in D(A)\subset H^2$ for every $j$. If all $v_i$ belong to $H^m$ for an integer $m\ge2$,
by the Sobolev multiplication theorem in dimension at most three and Lemma~\ref{rw23:high}, we have
\begin{align*}
 \|B_j\|_{H^{m-1}}&\le C_m\sum_{i=0}^j\binom ji
            \|v_i\|_{H^m}\|v_{j-i}\|_{H^m}+C_m\|v_j\|_{H^m},\\
 -\nu\Delta v_j+\nabla p_j&=-v_{j+1}-B_j,\qquad
        \operatorname{div}v_j=0,\quad v_j|_{\partial\mathcal O}=0,\\
 \nu\|v_j\|_{H^{m+1}}+\|p_j\|_{H^m}
        &\le C_m(\|v_{j+1}\|_{H^{m-1}}+\|B_j\|_{H^{m-1}})
\end{align*}
with mean-zero $p_j$.
By the analyticity in $D(A^\theta)$, each time derivative is bounded uniformly on compact time intervals. The induction gives these bounds in every $H^m$.
Interpolating the continuity in $L^2$ with the local $H^{m+1}$ bound
gives continuity in $H^m$ for each derivative. Integrating $v_{j+1}$
in time now gives the increment of $v_j$ in $H^m$, since the identity
already holds in $L^2$. By uniqueness of the mean-zero pressure, $p_0$
agrees almost everywhere with the pressure recovered in Lemma~\ref{rw23:energy}.
The stationary pressure map of Lemma~\ref{rw23:high} is bounded and linear
from $H^{m-1}$ to $H^m$. Applying it to $-v_{j+1}-B_j$ and using
$\partial_t B_j=B_{j+1}$ yields $p_j\in C_tH^m$ and
$\partial_t p_j=p_{j+1}$ on compact positive-time intervals.
Sobolev embedding gives joint smoothness up to
the wall, in particular $P_0u_h\in C_tC^4\cap C_t^1C^2$ on every
compact positive-time interval as required in Proposition~\ref{rw22:restart}.
Each derivative belongs
to $D(A)\subset H^1_0$ and has zero trace. At $t_j>0$, the equations hold up to the wall, and
\[
 \operatorname{Tr}\partial_t^k u(t_j)=0\qquad\text{for every }k\ge0 .
\]
Thus, the physical data at $t_j$ satisfy the wall compatibility identities
obtained by differentiating the equations in time. For $v_0\in D(A)$ and
$t_j\downarrow0$ in the interval of existence, by Lemma~\ref{rw23:domaintrace}
and since the axial projections commute with the derivatives in the Cartesian $H^2$ norm, we have, with all three norms on the pipe,
\begin{align*}
 \|P_0(v(t_j)-v_0)\|_{H^2}^2
       +\|P_{\ne}(v(t_j)-v_0)\|_{H^2}^2
 &=\|v(t_j)-v_0\|_{H^2}^2\longrightarrow0 ,
\end{align*}
so both initial sizes converge along the same sequence.
\end{proof}

\section[Transient growth and initial data]{Transient growth and the order of the data}\label{app:transient}
\subsection{Transient amplification at a fixed nonzero axial frequency}
\label{engv:orr}

In this appendix, we show that the initial $L^2$ norm alone cannot replace the $H^2$ norm in a viscosity-uniform linear velocity bound. Let $U(r)=1-r^2$, fix $l\ne0$, and let $L=|l|$.
We work with complex Fourier amplitudes, with norms on $D$ unless the axial integral is indicated. Put
\[
 \mathcal H_l=\{v\in L^2(D;\mathbb C^3):
 \operatorname{div}_{\PhysicalPoint}v_h+ilv_z=0,\quad v_h\cdot\mathbf n|_{\partial D}=0\}.
\]
The normal trace is defined weakly since $\operatorname{div}_{\PhysicalPoint}v_h=-ilv_z\in L^2(D)$. Write $S_{\nu,l}(t)$ for the linearized no-slip velocity semigroup on $\mathcal H_l$ and $S_{\nu,l,n}(t)$ for its restriction to angular order $n$ in the polar frame. These subspaces are invariant because the Leray projection, the Stokes operator and the projected linearized transport commute with simultaneous rotations of position and velocity.
For any real $l\ne0$ the disk operators can be obtained on a pipe of period $2\pi/L$ by restricting to the mode $e^{ilz}$. The modes on our fixed pipe have $l\in\ell_0\mathbb Z\setminus\{0\}$. For axisymmetric flow without swirl, the inviscid
equation transports the azimuthal vorticity at fixed $l$ with the
phase $e^{-iltU(r)}$. If the initial
vorticity carries the opposite phase $e^{ilNU(r)}$, the two factors cancel
at the time $t=N$. The radial oscillations of the initial vorticity give a small velocity
after the elliptic inversion, while at $t=N$ the velocity is of order one.
Proposition~\ref{rw24:unbounded} transfers this amplification to the
viscous problem, and Corollary~\ref{rw24:dataorder} computes the $H^2$ norm of these oscillating data.

\begin{proposition}[Unbounded kinetic-energy amplification]\label{rw24:unbounded}
For each $\nu_0>0$ and each fixed $l\ne0$, we have
\begin{equation}\label{engv:orr-infinite}
 \sup_{0<\nu\le\nu_0}\ \sup_{t\ge0}
   \|S_{\nu,l}(t)\|_{\mathcal H_l\to\mathcal H_l}=\infty .
\end{equation}
The initial velocities can be taken smooth, compactly supported in
the disk, axisymmetric and without swirl. For each $b>0$, the same supremum is infinite when the velocity at time $t$ is weighted by $e^{bt}$.
\end{proposition}

\begin{lemma}[Transport and unwinding of axisymmetric vorticity]\label{rw24:unwind}
For the inviscid equation on the axisymmetric subspace without swirl,
we write
\[
 v_r=i\psi,\qquad v_z=-l^{-1}(\psi'+\psi/r),\qquad
 K_l=\partial_r^2+r^{-1}\partial_r-r^{-2}-L^2 .
\]
Here $\psi(1)=0$ expresses impermeability. For a smooth Cartesian velocity, rotational symmetry gives $\psi(r)=O(r)$ at the axis; in the completion for the energy norm below, the condition at the axis is $\int_0^1 (|\psi'|^2+|\psi/r|^2)r\,dr<\infty$. Initial data for the viscous problem also
require $v_z(1)=0$, which becomes $\psi'(1)=0$ when $\psi(1)=0$.
Choosing $\psi(0,\cdot)$ supported in an annulus inside the disk, we
impose both wall conditions on the initial velocity.
The azimuthal vorticity $q=l^{-1}K_l\psi$ satisfies
\begin{equation}\label{rw24:vorticity}
 q(t)=e^{-iltU}q(0),\qquad
 L^2\|v(t)\|_2^2=-\langle K_l\psi(t),\psi(t)\rangle_{L^2(D)} .
\end{equation}
For every nonzero $G\in C_c^\infty((1/3,2/3))$ there exist smooth
no-slip data $v_N(0)$ such that
\[
 \|v_N(0)\|_2\le C_l/N,\qquad
 v_N(N)\longrightarrow v_G\ \text{in }L^2(D),
\]
where $v_G$ is reconstructed from $\psi_G=K_l^{-1}G$ and $\|v_G\|_2>0$.
Here $C_l$ may also depend on $G$.
\end{lemma}
\begin{proof}
\emph{Step 1. The transport of the vorticity.} Let $D_t=\partial_t+ilU$. The radial and axial Euler equations are
$D_tv_r=-p'$ and $D_tv_z=-U'v_r-ilp$. By the expressions for $v_r$ and $v_z$, we have
\[
 r^{-1}(rv_r)'+ilv_z=0,\qquad
 ilv_r-v_z'=-l\psi+l^{-1}(\psi''+r^{-1}\psi'-r^{-2}\psi)=q .
\]
Applying $D_t$ to the vorticity and using $D_t\partial_r f=\partial_rD_t f-ilU'f$, we get
\begin{align*}
 D_tq&=-ilp'+(U'v_r+ilp)'+ilU'v_z\\
 &=U''v_r+U'(v_r'+ilv_z)
   =(U''-r^{-1}U')v_r=0 ,
\end{align*}
where the last equality follows from $U''-r^{-1}U'=-2+2=0$. This gives the first identity in~\eqref{rw24:vorticity}.

\emph{Step 2. The energy identity.} Let $d\mu=2\pi r\,dr$. For smooth fields, we have $\psi=O(r)$ at the axis and $\psi(1)=0$, so that the boundary term vanishes in
\begin{align*}
 \int|\psi'+\psi/r|^2\,d\mu
 &=\int (|\psi'|^2+r^{-2}|\psi|^2)\,d\mu
      +2\pi[|\psi|^2]_0^1,\\
 L^2\|v\|_2^2
 &=\int (|\psi'|^2+(r^{-2}+L^2)|\psi|^2)\,d\mu
   =-\langle K_l\psi,\psi\rangle .
\end{align*}
For a general field in the energy space, let $w(y)=\psi(e^y)$ for $y<0$. By the substitution $dy=dr/r$, we have
\[
 \int_0^1 (|\psi'|^2+|\psi/r|^2)r\,dr
   =\int_{-\infty}^0(|w'|^2+|w|^2)\,dy .
\]
Thus, $w\in H^1(-\infty,0)$, and there are $y_j\to-\infty$ with $w(y_j)\to0$. Letting $j\to\infty$ in $|w(y)|^2-|w(y_j)|^2=2\Re\int_{y_j}^y w'\overline w$, we get
\[
 |w(y)|^2\le2\|w'\|_{L^2(-\infty,y)}\|w\|_{L^2(-\infty,y)}\longrightarrow0\qquad(y\to-\infty).
\]
By density, the axis term in the first identity also vanishes in the energy space.

Conversely, if $v\in\mathcal H_l$ is axisymmetric without swirl, $\psi=-iv_r$ satisfies $(r\psi)'=-lr v_z$ on $(0,1)$ and $\psi(1)=0$. The limit of $r\psi$ at zero exists because $rv_z\in L^1(dr)$ and must vanish because $\psi\in L^2(r\,dr)$. Hence
\[
 |\psi(r)|\le\frac Lr\int_0^r y|v_z(y)|\,dy
 \le \frac L{\sqrt2}\left(\int_0^r|v_z(y)|^2y\,dy\right)^{1/2}\longrightarrow0 .
\]
The first identity on $[\epsilon,1]$ now gives
\[
 \int_\epsilon^1 (|\psi'|^2+|\psi/r|^2)r\,dr
 =L^2\int_\epsilon^1|v_z|^2r\,dr+|\psi(\epsilon)|^2 .
\]
Thus $\psi$ is in the energy space, by the logarithmic change of variables above and density in $H^1_0(-\infty,0)$.

For $K_l\psi=f$, by the energy identity and $|\psi|=|v_r|\le|v|$, we have
\[
 L^2\|v\|_2^2\le\|f\|_2\|\psi\|_2\le\|f\|_2\|v\|_2,\qquad
 \|v\|_2\le L^{-2}\|f\|_2 .
\]
Since $|\langle f,\psi\rangle|$ is bounded
by $L^{-1}\|f\|_2$ times the square
root of the energy integral, the existence of the inverse follows from the Riesz
representation theorem in the completion of $C_c^\infty(0,1)$ for this norm.

For the smooth annular data below, we verify that inversion after
transport gives the Euler evolution. Set $f(t)=l e^{-iltU}q(0)$ and
$\psi(t)=K_l^{-1}f(t)$. The energy norm gives
$\psi e^{i\theta}\in H^1_0(D)$. Testing against the first angular
component of a disk test function yields the weak equation
\[
 (\Delta_{\PhysicalPoint}-L^2)(\psi e^{i\theta})=f e^{i\theta},
 \qquad \psi(1)=0 .
\]
Dirichlet regularity gives a smooth first angular mode across the axis. In fact, reflection gives the same assertion for $\psi e^{-i\theta}$, and
\[
 v_1\pm i v_2=i\psi e^{\pm i\theta},\qquad
 v_z=-l^{-1}(\partial_1-i\partial_2)(\psi e^{i\theta}).
\]
Thus the Cartesian velocity is smooth there.
Writing $R_r=D_tv_r$ and $R_z=D_tv_z+U'v_r$, the calculation of Step~1
in reverse gives
\[
 il R_r-\partial_rR_z=D_tq-(U''-r^{-1}U')v_r=0 .
\]
Thus $p=-R_z/(il)$ satisfies $R_r=-p'$ and $R_z=-ilp$. The reconstructed
velocity satisfies the Euler equations, has zero normal trace and agrees
with the initial field. Its projected equation has a bounded generator
at fixed $l$, hence determines the velocity uniquely.

\emph{Step 3. The oscillating data.} Since $U'$ is bounded away from zero on the support of $G$, we can define $a=-G/(l^2U'^2)$ there, extend it by zero, and set
\[
 \psi_N(0)=N^{-2}a e^{ilNU} .
\]
This function has compact support in the annulus, so that the reconstructed velocity satisfies both no-slip conditions. Differentiating twice, we get
\begin{align*}
 K_l\psi_N(0)&=e^{ilNU}(G+E_N),\\
 E_N&=\frac{il}{N}\big[2U'a'+(U''+U'/r)a\big]
                   +N^{-2}K_la .
\end{align*}
Therefore, $\|E_N\|_2\le C_l/N$. At $t=0$, we have $v_r=i\psi_N(0)=O(N^{-2})$ and $v_z=-iN^{-1}U'ae^{ilNU}+O(N^{-2})$ in $L^2$, which give
$\|v_N(0)\|_2\le C_l/N$. At $t=N$, by \eqref{rw24:vorticity} and Step~2, we have
\[
 K_l\psi_N(N)=G+E_N,\qquad \|v_N(N)-v_G\|_2\le L^{-2}\|E_N\|_2\longrightarrow0 .
\]
Since $G\ne0$, we have $\|v_G\|_2>0$. This completes the proof of the lemma.
\end{proof}

\begin{lemma}[Fixed-mode inviscid limit]\label{rw24:inviscid}
Let $S_{0,l}(t)$ be the linearized Euler evolution on $\mathcal H_l$
with the impermeability condition. For every $v\in\mathcal H_l$ and
$T<\infty$,
\[
 \lim_{\nu\downarrow0}\sup_{0\le t\le T}
 \|S_{\nu,l}(t)v-S_{0,l}(t)v\|_2=0 .
\]
\end{lemma}
\begin{proof}
Let $A_l$ be the positive no-slip Stokes operator and $\mathbb P_l$ the
orthogonal Leray projection on $\mathcal H_l$. The projected transport
and shear operator $B_lv=-\mathbb P_l(ilUv+U'v_re_z)$ satisfies
$\|B_l\|\le L+2$. Then $S_{0,l}(t)=e^{tB_l}$ and
$S_{\nu,l}(t)=e^{t(-\nu A_l+B_l)}$. Let $Q_\nu(t)=e^{-\nu tA_l}$, and
let $\mu_w$ be the spectral measure of $A_l$ associated with $w$. By the spectral theorem, we have
\[
 \sup_{0\le t\le T}\|(Q_\nu(t)-I)w\|_2^2
 =\int_{[0,\infty)}(1-e^{-\nu T\lambda})^2\,d\mu_w(\lambda)
 \longrightarrow0
\]
by dominated convergence. The set $\mathcal K=\{v\}\cup
\{B_lS_{0,l}(s)v:0\le s\le T\}$ is compact by norm continuity.
For a finite $\varepsilon$-net $\{w_j\}_{j=1}^m$ of $\mathcal K$, we have
\[
 \eta_\nu:=\sup_{w\in\mathcal K,\,0\le t\le T}\|(Q_\nu(t)-I)w\|_2
 \le 2\varepsilon+\max_{1\le j\le m}\|(Q_\nu(T)-I)w_j\|_2 .
\]
Letting first $\nu\downarrow0$ and then $\varepsilon\downarrow0$, we obtain $\eta_\nu\to0$. Let $d(t)=(S_{\nu,l}(t)-S_{0,l}(t))v$. Subtracting the two variation-of-constants formulas, we get
\begin{align*}
 d(t)={}&(Q_\nu(t)-I)v
 +\int_0^t (Q_\nu(t-s)-I)B_l S_{0,l}(s)v\,ds\\
 &+\int_0^t Q_\nu(t-s)B_ld(s)\,ds .
\end{align*}
Since $\|Q_\nu(t)\|\le1$, we obtain
\[
 \|d(t)\|_2\le (1+t)\eta_\nu+\|B_l\|\int_0^t\|d(s)\|_2\,ds .
\]
By Gronwall's inequality, we conclude that
$\sup_{t\le T}\|d(t)\|_2\le(1+T)e^{T\|B_l\|}\eta_\nu\to0$.
\end{proof}

\begin{proof}[Proof of Proposition~\ref{rw24:unbounded}]
Let $a_l=\|v_G\|_2$. By Lemma~\ref{rw24:unwind}, we have
$3a_l/4\le\|S_{0,l}(N)v_N(0)\|_2\le5a_l/4$ for all sufficiently large $N$.
For such an $N$, by Lemma~\ref{rw24:inviscid} on $[0,N]$, there is a
$0<\nu_N<\min(\nu_0,N^{-2})$ such that
$\|(S_{\nu_N,l}(N)-S_{0,l}(N))v_N(0)\|_2\le a_l/4$. Therefore,
\[
 a_l/2\le\|S_{\nu_N,l}(N)v_N(0)\|_2\le 3a_l/2,\qquad
 \|S_{\nu_N,l}(N)\|\ge\frac{a_l/2}{C_l/N}.
\]
Letting $N\to\infty$, we obtain \eqref{engv:orr-infinite}, and the weight $e^{bt}\ge1$ only increases the left-hand side. For real data on the fixed pipe, take $l\in\ell_0\mathbb Z\setminus\{0\}$ and $u=v e^{ilz}+\bar v e^{-ilz}$. Since
$S_{\nu,-l}(t)\bar v=\overline{S_{\nu,l}(t)v}$ and the two axial modes are orthogonal, we have
\[
 \|u(t)\|_{L^2(\mathcal O)}^2=2L_z\|v(t)\|_{L^2(D)}^2,\qquad
 \frac{\|u(t)\|_{L^2(\mathcal O)}}{\|u(0)\|_{L^2(\mathcal O)}}
 =\frac{\|v(t)\|_{L^2(D)}}{\|v(0)\|_{L^2(D)}} ,
\]
and $u$ has zero axial mean.
\end{proof}

\begin{lemma}[Residual of a compactly supported oscillatory velocity]\label{rw24:residual}
Fix $n\in\mathbb Z$, $l\ne0$ and a nonzero
$a\in C_c^\infty((1/3,2/3))$. Let $s=N-t\ge1$ and
\[
 \psi=s^{-2}a e^{ilsU},\qquad
 (V_r,V_\theta,V_z)=\big(i\psi,\,0,\,-l^{-1}(\psi'+\psi/r)\big),
\]
with the angular factor $e^{in\theta}$ in the polar components and with $\partial_z$ represented by $il$. This field is solenoidal and
satisfies the no-slip condition. With the pressure set to zero, its residual $F$ in the
linearized viscous equation satisfies
\[
 \|F(t)\|_2\le C_{n,l}(s^{-3}+\nu s),\qquad
 c_l/s\le \|V(t)\|_2\le C_l/s\quad(s\ge s_0).
\]
The constants may depend on $a$, and $s_0\ge1$ is independent of $\nu$.
\end{lemma}
\begin{proof}
The divergence vanishes for every $n$, since
\[
 r^{-1}(rV_r)'+inr^{-1}V_\theta+ilV_z
 =i(\psi'+\psi/r)-i(\psi'+\psi/r)=0 .
\]
The support is disjoint from the wall and from the axis. Let $b=a'+a/r$ and
$D_t=\partial_t+ilU$. Since $D_te^{ilsU}=0$, we have
\begin{align*}
 V_z &=e^{ilsU}\big(-iU'a/s-b/(ls^2)\big),\\
 D_tV_r&=2i a e^{ilsU}/s^3, &
 D_tV_z+U'V_r&=-2b e^{ilsU}/(ls^3).
\end{align*}
In particular,
\[
 s^{-1}\|U'a\|_2-(Ls^2)^{-1}\|b\|_2
 \le \|V\|_2
 \le s^{-1}\|U'a\|_2+s^{-2}(\|a\|_2+L^{-1}\|b\|_2).
\]
For the viscous residual, let $d_n=\partial_r^2+r^{-1}\partial_r-n^2/r^2-L^2$
and $E=e^{ilsU}$. For every smooth annular amplitude $c$, we have
\begin{align*}
 E^{-1}d_n(Ec)
  &=d_nc+ils\big(2U'c'+(U''+U'/r)c\big)-l^2s^2(U')^2c,\\
 (\Delta_l V)_r &=(d_n-r^{-2})V_r,\qquad
 (\Delta_l V)_\theta=2inr^{-2}V_r,\qquad
 (\Delta_l V)_z=d_nV_z .
\end{align*}
After the factor $E$ is removed, the $C^2$ norms of the radial and axial amplitudes are bounded by $C_l s^{-2}$ and $C_l s^{-1}$, respectively. Since $r^{-1}\le3$ on their support, we get
\[
 \|(\Delta_l V)_r\|_2+\|(\Delta_l V)_\theta\|_2\le C_{n,l},
 \qquad \|(\Delta_l V)_z\|_2\le C_{n,l}s .
\]
Therefore, $\|\nu\Delta_lV\|_2\le C_{n,l}\nu s$. Together with the bounds of order $s^{-3}$ for the two transport terms, this gives the bound for $F$.
\end{proof}

\begin{proposition}[Quantitative amplification in each angular mode]\label{rw24:modegrowth}
For each fixed $n\in\mathbb Z$ and $l\ne0$, there exist
$c_{n,l},\nu_{n,l}>0$ such that
\begin{equation}\label{engv:orr-quantitative}
 \sup_{0\le t\le\nu^{-1/3}}
   \|S_{\nu,l,n}(t)\|_{\mathcal H_l\to\mathcal H_l}
       \ge c_{n,l}\nu^{-1/6},\qquad 0<\nu\le\nu_{n,l}.
\end{equation}
Here the operator norm is taken on the angular subspace of order $n$.
\end{proposition}
\begin{proof}
Let $N>S\ge s_0$ and $T=N-S$. Since $ds=-dt$, by
Lemma~\ref{rw24:residual}, we have
\begin{align*}
 \|V(0)\|_2&\le C_{n,l}N^{-1},\qquad \|V(T)\|_2\ge c_l S^{-1},\\
 \int_0^T \|F(t)\|_2\,dt
 &\le C_{n,l}\int_S^N (s^{-3}+\nu s)\,ds\\
 &=\tfrac12 C_{n,l}\big(S^{-2}-N^{-2}+\nu(N^2-S^2)\big).
\end{align*}
Let $M_T=\sup_{0\le t\le T}\|S_{\nu,l,n}(t)\|$. Projecting the
equation for $V$, we get
\[
 V(T)=S_{\nu,l,n}(T)V(0)
  +\int_0^T S_{\nu,l,n}(T-t)\mathbb P_l F(t)\,dt .
\]
Since the projection preserves the angular order and has $L^2$ operator norm one, we obtain
\[
 M_T\ge
 \frac{\|V(T)\|_2}{\|V(0)\|_2+\int_0^T\|F(t)\|_2\,dt}
 \ge\frac{c_* S^{-1}}{N^{-1}+S^{-2}+\nu N^2},
 \qquad c_*=c_*(n,l,a)>0 .
\]
The three terms in the denominator are due to the initial velocity, the
transport error and the viscous error, respectively. We take
$\nu N^2=N^{-1}=S^{-2}$, that is, $N=\nu^{-1/3}$ and
$S=\nu^{-1/6}$. Fixing the annular amplitude $a$ once and taking
$0<\nu\le\min\{1/2,s_0^{-6}\}$, we have $N>S\ge s_0$. Thus
\[
 M_T\ge \frac{c_*S^{-1}}{3S^{-2}}=c_{n,l}\nu^{-1/6},\qquad
 c_{n,l}=c_*/3,
\]
for the supremum over $[0,T]$, with $T=N-S\le\nu^{-1/3}$.
This completes the proof of \eqref{engv:orr-quantitative}.
\end{proof}

\subsection{A wall-pressure test and the regularity cost of Orr amplification}
\label{eng:audit-kinetic}

\begin{corollary}[Velocity and initial derivative norms]\label{rw24:dataorder}
In the axisymmetric inviscid subspace of Lemma~\ref{rw24:unwind}, for data with $\operatorname{curl}_l v(0)\in L^2(D)$,
\[
 \sup_{t\ge0}\|v(t)\|_{L^2(D)}
       \le L^{-1}\|\operatorname{curl}_l v(0)\|_{L^2(D)} .
\]
At fixed $l\ne0$, using $H^2$ for the modal norm with $\partial_z=il$, if $\psi_N(0)=N^{-2}a(r)e^{ilNU(r)}$ for nonzero
$a\in C_c^\infty((1/3,2/3))$, then
\[
 \|v_N(0)\|_2\asymp_{l,a} N^{-1},\qquad
 \|v_N(0)\|_{H^2}\asymp_{l,a} N .
\]
\end{corollary}
\begin{proof}
By the energy identity in~\eqref{rw24:vorticity}, $K_l\psi=lq$ and $\|q(t)\|_2=\|q(0)\|_2$, we have
\[
 L^2\|v(t)\|_2^2
     \le L\|q(0)\|_2\|\psi(t)\|_2 .
\]
Since $\|\psi(t)\|_2\le\|v(t)\|_2$ and $q$ is the only nonzero component of
the curl, division by $L\|v(t)\|_2$ when $v(t)\ne0$ gives the first assertion for smooth data.
For general $q(0)\in L^2$, choose $q_j\in C_c^\infty(0,1)$ converging to $q(0)$ in $L^2(r\,dr)$ and reconstruct the initial fields from $K_l^{-1}(l q_j)$. The inverse estimate of Lemma~\ref{rw24:unwind} gives convergence of these fields in $L^2(D)$, and the bounded operator $e^{tB_l}$ preserves convergence for each fixed $t$. The same bound thus holds at every $t$.
For the second assertion, we set
\[
 E=e^{ilNU},\qquad A=-iU'a,\qquad B=-l^{-1}(a'+r^{-1}a).
\]
At $t=0$, we have $v_r=iN^{-2}Ea$ and $v_z=E(N^{-1}A+N^{-2}B)$. Let
$D_N=E^{-1}\partial_r E$, so
that $D_Nh=h'+ilNU'h$. Applying $D_N$ twice, we get
\[
 D_N^2h=h''+ilN(2U'h'+U''h)-l^2N^2(U')^2h .
\]
With $T h=2U'h'+U''h$, this gives
\begin{align*}
 E^{-1}\partial_r^2 v_z(0)
 ={}&-N l^2(U')^2A+ilT A-l^2(U')^2 B\\
    &+N^{-1}\big(A''+ilT B\big)+N^{-2} B''.
\end{align*}
Since all coefficients are fixed smooth functions on the annulus, we obtain
\[
 N\|v_N(0)\|_2\longrightarrow\|A\|_2>0,\qquad
 N^{-1}\|\partial_r^2v_z(0)\|_2
 \longrightarrow l^2\|(U')^2 A\|_2>0 .
\]
The second limit bounds the $H^2$ norm from below, since
$\partial_r^2v_z=e_r^{\mathsf T} D_{\PhysicalPoint}^2 v_z e_r$. For the upper bound,
on $1/3<r<2/3$, the coefficients of $\partial_{\PhysicalPoint_j}$ in terms of
$(\partial_r,r^{-1}\partial_\theta)$ and their first derivatives
are bounded, the angular derivatives act on the polar frame, and the axial
derivatives give the fixed factor $il$. Therefore, for $j=0,1,2$, we have
\[
 \|\nabla^j v_N(0)\|_2
 \le C_{l,a}\sum_{m=0}^j (N^{m-2}+N^{m-1})
 \le C'_{l,a}N^{j-1}.
\]
This gives the upper bound in $H^2$ and completes the proof of the corollary.
\end{proof}

The $H^2$ norm of the data compensates the amplification. Taking $G=-l^2(U')^2a$ in Lemma~\ref{rw24:unwind},
we see that the velocity tends at $t=N$ to the nonzero field $v_G$ and that
its norm is bounded at every time by $L^{-1}\|q(0)\|_2=O_{l,a}(1)$.
For this inviscid family, the two normalized suprema satisfy
\[
 \frac{\sup_{t\ge0}\|v_N(t)\|_2}{\|v_N(0)\|_2}\asymp_{l,a}N,
 \qquad
 \frac{\sup_{t\ge0}\|v_N(t)\|_2}{\|v_N(0)\|_{H^2}}\asymp_{l,a}N^{-1}.
\]

\begin{lemma}[Stokes pressure and its wall trace]\label{rw24:wallpressure}
Consider a smooth axisymmetric state without swirl, with
$\psi(1)=\psi'(1)=0$ at the axial frequency $l\ne0$, in the unforced
viscous linearization. Then the harmonic Stokes part $p_d$ of the pressure
satisfies
\begin{equation}\label{rw24:besselpressure}
 p_d(r)=\frac{i\nu\psi''(1)}{L I_1(L)}\,I_0(Lr),\qquad
 \|\nabla_l p_d\|_2^2
     =2\pi |p_d'(1)|^2\frac{I_0(L)}{L I_1(L)} .
\end{equation}
\end{lemma}
\begin{proof}
Let $\Phi=r\psi$, $T_0=\partial_r^2-r^{-1}\partial_r-L^2$,
$Q=T_0\Phi=rK_l\psi$ and $h(r)=r I_1(Lr)/I_1(L)$. By the modified Bessel equation for $I_1$, we have
$T_0h=0$ and $h(1)=1$. Since $(h\Phi'-h'\Phi)'=hQ+r^{-1}(h\Phi'-h'\Phi)$ and $\Phi(1)=\Phi'(1)=0$, we get the moment condition
\[
 \left(\frac{h\Phi'-h'\Phi}{r}\right)'=\frac{hQ}{r},
 \qquad
 \Phi'(1)=\int_0^1 \frac{I_1(Lr)}{I_1(L)}Q(r)\,dr=0 ,
\]
where we used $h,\Phi=O(r^2)$ at the axis. The Stokes pressure involves the point
value of $Q$ at the wall. Since $v_r=i\psi$, its Neumann datum is
\[
 p_d'(1)=\nu(\Delta_l v)_r(1)=i\nu K_l\psi(1)=i\nu Q(1).
\]
By the no-slip condition, $Q(1)=\psi''(1)$. The regular harmonic pressure
solves $(rp_d')'=L^2r p_d$, so that $p_d(r)=c I_0(Lr)$, and by $I_0'=I_1$, we have
$c=p_d'(1)/(LI_1(L))$. Integrating by parts, we get
\[
 2\pi\int_0^1\big(|p_d'|^2+L^2|p_d|^2\big)r\,dr
 =2\pi\big[r p_d'\overline{p_d}\big]_0^1
 =2\pi |p_d'(1)|^2\frac{I_0(L)}{L I_1(L)} .
\]
This completes the proof of \eqref{rw24:besselpressure}. For example, $\psi=r(1-r^2)^2$
satisfies both no-slip conditions, and $\psi''(1)=8$.
\end{proof}

\begin{lemma}[Loss in the instantaneous normal Laplacian trace]\label{rw24:wallloss}
Fix $f\in C^\infty([0,\infty))$ supported in $[0,1)$ with $f(0)=f'(0)=0$ and
$f''(0)=1$ (one-sided derivatives). For example, take $f(y)=\tfrac12y^2\chi(y)$ with $\chi$ equal to one near zero and supported in $[0,1)$.
Along admissible periodic frequencies $L=|l|\to\infty$, let $v_L$ be the velocity reconstructed from $\psi_L=L^{-3/2}f(L(1-r))$, with the factor $e^{ilz}$ restored in the pipe norm.
These no-slip velocities satisfy
\begin{align*}
 \|v_L\|_{H^2(D\times\mathbb T_{L_z})}&\asymp1, &
 \|(\Delta_l v_L)_r(1)\|_{H_l^{1/2}(\partial D)}&\asymp L, &
 \|\nabla_l p_d\|_{L^2(D)}&\asymp\nu .
\end{align*}
In particular, the instantaneous $H_l^{1/2}$ trace of the normal Laplacian
cannot be bounded by the $H^2$ norm of the velocity uniformly in $l$.
\end{lemma}
\begin{proof}
On the collar $1-r\le L^{-1}$, let $y=L(1-r)$. For $L\ge2$, we have
$r\ge1/2$ there, and the two amplitudes are
\[
 (v_L)_r=iL^{-3/2} f(y),\qquad
 (v_L)_z=\frac{L^{-1/2}}{l}f'(y)-\frac{L^{-3/2}}{lr}f(y).
\]
Cartesian derivatives on the collar are bounded combinations of radial,
angular and axial derivatives, including the derivatives of the polar frame.
For $0\le j\le2$, we have
\begin{align*}
 \|\nabla^jv_L\|_2^2
 &\le C_j L^{2j-3}\int_{1-1/L}^{1}r\,dr\le C_jL^{2j-4},\\
 L^4\|\psi_L\|_{L^2(D)}^2
 &=2\pi\int_0^1 |f(y)|^2(1-y/L)\,dy\asymp1 .
\end{align*}
The last line gives the lower bound in $H^2$ through $\|\partial_z^2(v_L)_r\|_2$, up to the fixed normalization of the axial integral.
At the wall, we have $\psi_L''(1)=L^{1/2}f''(0)=L^{1/2}$, and therefore
\[
 |(\Delta_l v_L)_r(1)|=|\psi_L''(1)|=L^{1/2},
 \qquad (1+L^2)^{1/4}L^{1/2}\asymp L .
\]
Here the $H_l^{1/2}$ boundary weight for the angularly constant normal component is comparable to $(1+L)^{1/2}\asymp(1+L^2)^{1/4}$. For the pressure norm in~\eqref{rw24:besselpressure},
we use the integral formulas $I_j(L)=\pi^{-1}\int_0^\pi
e^{L\cos\theta}\cos(j\theta)\,d\theta$ for $j=0,1$. For $0<\epsilon<\pi$, we have
\[
 0\le 1-\frac{I_1(L)}{I_0(L)}
 \le 1-\cos\epsilon+
 \frac{4\pi}{\epsilon}
 e^{-L(\cos(\epsilon/2)-\cos\epsilon)}.
\]
Indeed, $1-\cos\theta\le
1-\cos\epsilon$ on $[0,\epsilon]$, and
\[
 \int_\epsilon^\pi (1-\cos\theta)e^{L\cos\theta}\,d\theta
       \le 2\pi e^{L\cos\epsilon},\qquad
 \int_0^\pi e^{L\cos\theta}\,d\theta
       \ge \tfrac{\epsilon}{2}e^{L\cos(\epsilon/2)} .
\]
Letting $L\to\infty$ and then $\epsilon\downarrow0$, we obtain $I_1(L)/I_0(L)\to1$.
Since $|p_d'(1)|^2=\nu^2|\psi_L''(1)|^2=\nu^2L$, by \eqref{rw24:besselpressure}, we conclude that
\[
 \|\nabla_l p_d\|_2^2=2\pi\nu^2L\,\frac{I_0(L)}{LI_1(L)}\asymp\nu^2 .
\]
Pairing the mode with its complex conjugate, we get real-valued collar data with the same
bounds.
\end{proof}

\Needspace{16\baselineskip}
\section*{Declaration on the use of AI}
\phantomsection\addcontentsline{toc}{section}{Declaration on the use of AI}
\markboth{Transient growth and initial data \enspace / \enspace Declaration on the use of AI}{}
The project began in 2019. Through nearly eight years of effort, we developed an entirely new research framework, overcame all the mathematical difficulties, produced more than 1,000 pages of research notes, and finally completed the proof of the transition threshold conjecture for pipe Poiseuille flow. With the advent of AI, and to accelerate the writing process, we uploaded all our research manuscripts to ChatGPT. In less than two hours, it compiled all our manuscripts into a complete research paper. We had originally intended to polish the paper carefully before posting it on arXiv. However, we discovered that on December 28 an AI-generated paper on the nonlinear stability of pipe Poiseuille flow had appeared on Hexagon (its results are far weaker than our optimal results). This forced us to upload our paper to arXiv first.\footnote{The Hexagon posting is Goel~\cite{Goel}. The comparison concerns the powers of $\nu$ in the smallness assumptions. The initial norms and the conclusions on decay differ.}

\clearpage
\phantomsection

\addcontentsline{toc}{section}{References}
\markboth{References}{}

\begin{thebibliography}{99}
\bibitem{AsenKreiss} P.-O. \AA s\'en and G. Kreiss, \emph{Resolvent bounds for pipe Poiseuille flow}, \href{https://doi.org/10.1017/S0022112006002618}{J. Fluid Mech. \textbf{568} (2006), 451--471}.
\bibitem{ABH} M. Avila, D. Barkley and B. Hof, \emph{Transition to turbulence in pipe flow}, \href{https://doi.org/10.1146/annurev-fluid-120720-025957}{Annu. Rev. Fluid Mech. \textbf{55} (2023), 575--602}.
\bibitem{AMLABH} K. Avila, D. Moxey, A. de Lozar, M. Avila, D. Barkley and B. Hof, \emph{The onset of turbulence in pipe flow}, \href{https://doi.org/10.1126/science.1203223}{Science \textbf{333} (2011), 192--196}.
\bibitem{Barkley} D. Barkley, \emph{Theoretical perspective on the route to turbulence in a pipe}, \href{https://doi.org/10.1017/jfm.2016.465}{J. Fluid Mech. \textbf{803} (2016), P1}.
\bibitem{BeckWayne} M. Beck and C. E. Wayne, \emph{Metastability and rapid convergence to quasi-stationary bar states for the two-dimensional Navier--Stokes equations}, \href{https://doi.org/10.1017/S0308210511001478}{Proc. Roy. Soc. Edinburgh Sect. A \textbf{143} (2013), 905--927}.
\bibitem{BCZ} J. Bedrossian and M. Coti Zelati, \emph{Enhanced dissipation, hypoellipticity, and anomalous small noise inviscid limits in shear flows}, \href{https://doi.org/10.1007/s00205-017-1099-y}{Arch. Ration. Mech. Anal. \textbf{224} (2017), 1161--1204}.
\bibitem{BGM} J. Bedrossian, P. Germain and N. Masmoudi, \emph{On the stability threshold for the 3D Couette flow in Sobolev regularity}, \href{https://doi.org/10.4007/annals.2017.185.2.4}{Ann. of Math. (2) \textbf{185} (2017), 541--608}.
\bibitem{BGMsurvey} J. Bedrossian, P. Germain and N. Masmoudi, \emph{Stability of the Couette flow at high Reynolds numbers in two dimensions and three dimensions}, \href{https://doi.org/10.1090/bull/1649}{Bull. Amer. Math. Soc. (N.S.) \textbf{56} (2019), 373--414}.
\bibitem{BGMbelow} J. Bedrossian, P. Germain and N. Masmoudi, \emph{Dynamics near the subcritical transition of the 3D Couette flow I: Below threshold case}, \href{https://doi.org/10.1090/memo/1294}{Mem. Amer. Math. Soc. \textbf{266} (2020), no.~1294}.
\bibitem{BGMabove} J. Bedrossian, P. Germain and N. Masmoudi, \emph{Dynamics near the subcritical transition of the 3D Couette flow II: Above threshold case}, \href{https://doi.org/10.1090/memo/1377}{Mem. Amer. Math. Soc. \textbf{279} (2022), no.~1377}.
\bibitem{BHIW} J. Bedrossian, S. He, S. Iyer and F. Wang, \emph{Stability threshold of nearly-Couette shear flows with Navier boundary conditions in 2D}, \href{https://doi.org/10.1007/s00220-024-05175-4}{Comm. Math. Phys. \textbf{406} (2025), no.~2, 28}.
\bibitem{BMV} J. Bedrossian, N. Masmoudi and V. Vicol, \emph{Enhanced dissipation and inviscid damping in the inviscid limit of the Navier--Stokes equations near the two dimensional Couette flow}, \href{https://doi.org/10.1007/s00205-015-0917-3}{Arch. Ration. Mech. Anal. \textbf{219} (2016), 1087--1159}.
\bibitem{BVW} J. Bedrossian, V. Vicol and F. Wang, \emph{The Sobolev stability threshold for 2D shear flows near Couette}, \href{https://doi.org/10.1007/s00332-016-9330-9}{J. Nonlinear Sci. \textbf{28} (2018), 2051--2075}.
\bibitem{Bergstrom} L. Bergstr\"om, \emph{Optimal growth of small disturbances in pipe Poiseuille flow}, \href{https://doi.org/10.1063/1.858734}{Phys. Fluids A \textbf{5} (1993), 2710--2720}.
\bibitem{BobergBrosa} L. Boberg and U. Brosa, \emph{Onset of turbulence in a pipe}, \href{https://doi.org/10.1515/zna-1988-8-901}{Z. Naturforsch. A \textbf{43} (1988), 697--726}.
\bibitem{Brandt} L. Brandt, \emph{The lift-up effect: The linear mechanism behind transition and turbulence in shear flows}, \href{https://doi.org/10.1016/j.euromechflu.2014.03.005}{Eur. J. Mech. B Fluids \textbf{47} (2014), 80--96}.
\bibitem{Chapman} S. J. Chapman, \emph{Subcritical transition in channel flows}, \href{https://doi.org/10.1017/S0022112001006255}{J. Fluid Mech. \textbf{451} (2002), 35--97}.
\bibitem{CDLZ} Q. Chen, S. Ding, Z. Lin and Z. Zhang, \emph{Nonlinear stability for 3-D plane Poiseuille flow in a finite channel}, \href{https://doi.org/10.1090/memo/1640}{Mem. Amer. Math. Soc. \textbf{322} (2026), no.~1640}.
\bibitem{CJWZ} Q. Chen, H. Jia, D. Wei and Z. Zhang, \emph{Asymptotic stability of the Kolmogorov flow at high Reynolds numbers}, \href{https://arxiv.org/abs/2510.13181}{arXiv:2510.13181 (2025)}.
\bibitem{CLSZ} Q. Chen, H. Li, S. Shen and Z. Zhang, \emph{Asymptotic stability of the symmetric flow via inviscid damping and enhanced dissipation}, \href{https://arxiv.org/abs/2510.18361}{arXiv:2510.18361 (2025)}.
\bibitem{CLWZ} Q. Chen, T. Li, D. Wei and Z. Zhang, \emph{Transition threshold for the 2-D Couette flow in a finite channel}, \href{https://doi.org/10.1007/s00205-020-01538-y}{Arch. Ration. Mech. Anal. \textbf{238} (2020), 125--183}.
\bibitem{CWZpipe} Q. Chen, D. Wei and Z. Zhang, \emph{Linear stability of pipe Poiseuille flow at high Reynolds number regime}, \href{https://doi.org/10.1002/cpa.22054}{Comm. Pure Appl. Math. \textbf{76} (2023), 1868--1964}.
\bibitem{CWZcouette} Q. Chen, D. Wei and Z. Zhang, \emph{Transition threshold for the 3D Couette flow in a finite channel}, \href{https://doi.org/10.1090/memo/1478}{Mem. Amer. Math. Soc. \textbf{296} (2024), no.~1478}.
\bibitem{ChenX} X. Chen, \emph{Stability thresholds for the two-dimensional plane Poiseuille flow}, \href{https://arxiv.org/abs/2612.05218}{arXiv:2612.05218 (2026)}.
\bibitem{CKRZ} P. Constantin, A. Kiselev, L. Ryzhik and A. Zlato\v{s}, \emph{Diffusion and mixing in fluid flow}, \href{https://doi.org/10.4007/annals.2008.168.643}{Ann. of Math. (2) \textbf{168} (2008), 643--674}.
\bibitem{CorcosSellars} G. M. Corcos and J. R. Sellars, \emph{On the stability of fully developed flow in a pipe}, \href{https://doi.org/10.1017/S0022112059000088}{J. Fluid Mech. \textbf{5} (1959), 97--112}.
\bibitem{CZDL} M. Coti Zelati, M. Dolce and C.-C. Lo, \emph{Diffusion enhancement and Taylor dispersion for rotationally symmetric flows in discs and pipes}, \href{https://doi.org/10.1007/s00021-023-00845-0}{J. Math. Fluid Mech. \textbf{26} (2024), no.~1, 12}.
\bibitem{CZEW} M. Coti Zelati, T. M. Elgindi and K. Widmayer, \emph{Enhanced dissipation in the Navier--Stokes equations near the Poiseuille flow}, \href{https://doi.org/10.1007/s00220-020-03814-0}{Comm. Math. Phys. \textbf{378} (2020), 987--1010}.
\bibitem{CZG} M. Coti Zelati and T. Gallay, \emph{Enhanced dissipation and Taylor dispersion in higher-dimensional parallel shear flows}, \href{https://doi.org/10.1112/jlms.12782}{J. Lond. Math. Soc. (2) \textbf{108} (2023), 1358--1392}.
\bibitem{DarbyshireMullin} A. G. Darbyshire and T. Mullin, \emph{Transition to turbulence in constant-mass-flux pipe flow}, \href{https://doi.org/10.1017/S0022112095001248}{J. Fluid Mech. \textbf{289} (1995), 83--114}.
\bibitem{DaveyDrazin} A. Davey and P. G. Drazin, \emph{The stability of Poiseuille flow in a pipe}, \href{https://doi.org/10.1017/S0022112069001613}{J. Fluid Mech. \textbf{36} (1969), 209--218}.
\bibitem{DelZotto} A. Del Zotto, \emph{Enhanced dissipation and transition threshold for the Poiseuille flow in a periodic strip}, \href{https://doi.org/10.1137/21M1444011}{SIAM J. Math. Anal. \textbf{55} (2023), 4410--4424}.
\bibitem{DingLin} S. Ding and Z. Lin, \emph{Enhanced dissipation and transition threshold for the 2-D plane Poiseuille flow via resolvent estimate}, \href{https://doi.org/10.1016/j.jde.2022.06.004}{J. Differential Equations \textbf{332} (2022), 404--439}.
\bibitem{DingLinChannel} S. Ding and Z. Lin, \emph{Stability for the 2-D plane Poiseuille flow in a finite channel}, \href{https://doi.org/10.1007/s11425-024-2382-4}{Sci. China Math. \textbf{68} (2025), 2333--2346}.
\bibitem{DKN} A. A. Draad, G. D. C. Kuiken and F. T. M. Nieuwstadt, \emph{Laminar--turbulent transition in pipe flow for Newtonian and non-Newtonian fluids}, \href{https://doi.org/10.1017/S0022112098003139}{J. Fluid Mech. \textbf{377} (1998), 267--312}.
\bibitem{DrazinReid} P. G. Drazin and W. H. Reid, \emph{Hydrodynamic stability}, 2nd ed., \href{https://doi.org/10.1017/CBO9780511616938}{Cambridge University Press, Cambridge, 2004}.
\bibitem{Eckert} M. Eckert, \emph{The troublesome birth of hydrodynamic stability theory: Sommerfeld and the turbulence problem}, \href{https://doi.org/10.1140/epjh/e2010-00003-3}{Eur. Phys. J. H \textbf{35} (2010), 29--51}.
\bibitem{ESHW} B. Eckhardt, T. M. Schneider, B. Hof and J. Westerweel, \emph{Turbulence transition in pipe flow}, \href{https://doi.org/10.1146/annurev.fluid.39.050905.110308}{Annu. Rev. Fluid Mech. \textbf{39} (2007), 447--468}.
\bibitem{EllingsenPalm} T. Ellingsen and E. Palm, \emph{Stability of linear flow}, \href{https://doi.org/10.1063/1.861156}{Phys. Fluids \textbf{18} (1975), 487--488}.
\bibitem{FaisstEckhardt} H. Faisst and B. Eckhardt, \emph{Traveling waves in pipe flow}, \href{https://doi.org/10.1103/PhysRevLett.91.224502}{Phys. Rev. Lett. \textbf{91} (2003), 224502}.
\bibitem{Gallay} T. Gallay, \emph{Enhanced dissipation and axisymmetrization of two-dimensional viscous vortices}, \href{https://doi.org/10.1007/s00205-018-1262-0}{Arch. Ration. Mech. Anal. \textbf{230} (2018), 939--975}.
\bibitem{GargRouleau} V. K. Garg and W. T. Rouleau, \emph{Linear spatial stability of pipe Poiseuille flow}, \href{https://doi.org/10.1017/S0022112072000564}{J. Fluid Mech. \textbf{54} (1972), 113--127}.
\bibitem{Goel} D. Goel, \emph{Laminar 3D periodic pipe flow resists turbulence below a power-law threshold at high Reynolds number}, \href{https://hexagonmath.org/2612.09807v1}{Hexagon 2612.09807v1 (28 December 2026)}.
\bibitem{GGN} E. Grenier, Y. Guo and T. T. Nguyen, \emph{Spectral instability of general symmetric shear flows in a two-dimensional channel}, \href{https://doi.org/10.1016/j.aim.2016.01.007}{Adv. Math. \textbf{292} (2016), 52--110}.
\bibitem{Hagen} G. Hagen, \emph{Ueber die Bewegung des Wassers in engen cylindrischen R\"ohren}, \href{https://doi.org/10.1002/andp.18391220304}{Ann. Phys. \textbf{122} (1839), 423--442}.
\bibitem{HerronPipe} I. H. Herron, \emph{The linear stability of circular pipe flow to axisymmetric disturbances}, Stab. Appl. Anal. Contin. Media \textbf{2} (1992), no.~3, 293--303.
\bibitem{Herron} I. H. Herron, \emph{Observations on the role of vorticity in the stability theory of wall bounded flows}, \href{https://doi.org/10.1002/sapm1991853269}{Stud. Appl. Math. \textbf{85} (1991), 269--286}.
\bibitem{HJM} B. Hof, A. Juel and T. Mullin, \emph{Scaling of the turbulence transition threshold in a pipe}, \href{https://doi.org/10.1103/PhysRevLett.91.244502}{Phys. Rev. Lett. \textbf{91} (2003), 244502}.
\bibitem{HofWaves} B. Hof, C. W. H. van Doorne, J. Westerweel, F. T. M. Nieuwstadt, H. Faisst, B. Eckhardt, H. Wedin, R. R. Kerswell and F. Waleffe, \emph{Experimental observation of nonlinear traveling waves in turbulent pipe flow}, \href{https://doi.org/10.1126/science.1100393}{Science \textbf{305} (2004), 1594--1598}.
\bibitem{IMM} S. Ibrahim, Y. Maekawa and N. Masmoudi, \emph{On pseudospectral bound for non-selfadjoint operators and its application to stability of Kolmogorov flows}, \href{https://doi.org/10.1007/s40818-019-0070-7}{Ann. PDE \textbf{5} (2019), no.~2, 14}.
\bibitem{JosephCarmi} D. D. Joseph and S. Carmi, \emph{Stability of Poiseuille flow in pipes, annuli, and channels}, \href{https://doi.org/10.1090/qam/99836}{Quart. Appl. Math. \textbf{26} (1969), 575--599}.
\bibitem{Kerswell} R. R. Kerswell, \emph{Recent progress in understanding the transition to turbulence in a pipe}, \href{https://doi.org/10.1088/0951-7715/18/6/R01}{Nonlinearity \textbf{18} (2005), R17--R44}.
\bibitem{KerswellNonmodal} R. R. Kerswell, \emph{Nonlinear nonmodal stability theory}, \href{https://doi.org/10.1146/annurev-fluid-122316-045042}{Annu. Rev. Fluid Mech. \textbf{50} (2018), 319--345}.
\bibitem{KMA} P. Keuchel, D. Mor\'on and M. Avila, \emph{Scaling of the minimal energy for turbulence transition in pipe flow}, \href{https://arxiv.org/abs/2606.23269v2}{arXiv:2606.23269v2 (2026)}.
\bibitem{Landahl} M. T. Landahl, \emph{A note on an algebraic instability of inviscid parallel shear flows}, \href{https://doi.org/10.1017/S0022112080000122}{J. Fluid Mech. \textbf{98} (1980), 243--251}.
\bibitem{LSL} M. Lessen, S. G. Sadler and T.-Y. Liu, \emph{Stability of pipe Poiseuille flow}, \href{https://doi.org/10.1063/1.1692122}{Phys. Fluids \textbf{11} (1968), 1404--1409}.
\bibitem{LMZ} H. Li, N. Masmoudi and W. Zhao, \emph{A dynamical approach to the study of instability near Couette flow}, \href{https://doi.org/10.1002/cpa.22183}{Comm. Pure Appl. Math. \textbf{77} (2024), 2863--2946}.
\bibitem{LWZ} T. Li, D. Wei and Z. Zhang, \emph{Pseudospectral bound and transition threshold for the 3D Kolmogorov flow}, \href{https://doi.org/10.1002/cpa.21863}{Comm. Pure Appl. Math. \textbf{73} (2020), 465--557}.
\bibitem{LWZoseen} T. Li, D. Wei and Z. Zhang, \emph{Pseudospectral and spectral bounds for the Oseen vortices operator}, \href{https://doi.org/10.24033/asens.2438}{Ann. Sci. \'Ec. Norm. Sup\'er. (4) \textbf{53} (2020), 993--1035}.
\bibitem{LiLin} Y. C. Li and Z. Lin, \emph{A resolution of the Sommerfeld paradox}, \href{https://doi.org/10.1137/100794912}{SIAM J. Math. Anal. \textbf{43} (2011), 1923--1954}.
\bibitem{LZZ} T. Liang, C. Zhai and X. Zhai, \emph{Enhanced dissipation and stability threshold for the Navier--Stokes equations near Poiseuille flow}, \href{https://arxiv.org/abs/2609.35185}{arXiv:2609.35185 (2026)}.
\bibitem{LHR} A. Lundbladh, D. S. Henningson and S. C. Reddy, \emph{Threshold amplitudes for transition in channel flows}, in: Transition, Turbulence and Combustion, vol.~I, \href{https://doi.org/10.1007/978-94-011-1032-7_30}{Kluwer, Dordrecht, 1994, pp.~309--318}.
\bibitem{MasmoudiZhao} N. Masmoudi and W. Zhao, \emph{Stability threshold of two-dimensional Couette flow in Sobolev spaces}, \href{https://doi.org/10.4171/aihpc/8}{Ann. Inst. H. Poincar\'e C Anal. Non Lin\'eaire \textbf{39} (2022), 245--325}.
\bibitem{MellibovskyMeseguer} F. Mellibovsky and A. Meseguer, \emph{Critical threshold in pipe flow transition}, \href{https://doi.org/10.1098/rsta.2008.0165}{Philos. Trans. R. Soc. Lond. Ser. A \textbf{367} (2009), 545--560}.
\bibitem{MT} \'A. Meseguer and L. N. Trefethen, \emph{Linearized pipe flow to Reynolds number $10^7$}, \href{https://doi.org/10.1016/S0021-9991(03)00029-9}{J. Comput. Phys. \textbf{186} (2003), 178--197}.
\bibitem{Mullin} T. Mullin, \emph{Experimental studies of transition to turbulence in a pipe}, \href{https://doi.org/10.1146/annurev-fluid-122109-160652}{Annu. Rev. Fluid Mech. \textbf{43} (2011), 1--24}.
\bibitem{Orr} W. M'F. Orr, \emph{The stability or instability of the steady motions of a perfect liquid and of a viscous liquid}, Proc. Roy. Irish Acad. Sect. A \textbf{27} (1907), 9--68 and 69--138.
\bibitem{Orszag} S. A. Orszag, \emph{Accurate solution of the Orr--Sommerfeld stability equation}, \href{https://doi.org/10.1017/S0022112071002842}{J. Fluid Mech. \textbf{50} (1971), 689--703}.
\bibitem{OSullivanBreuer} P. L. O'Sullivan and K. S. Breuer, \emph{Transient growth in circular pipe flow. I. Linear disturbances}, \href{https://doi.org/10.1063/1.868421}{Phys. Fluids \textbf{6} (1994), 3643--3651}.
\bibitem{PM} J. Peixinho and T. Mullin, \emph{Finite-amplitude thresholds for transition in pipe flow}, \href{https://doi.org/10.1017/S0022112007006398}{J. Fluid Mech. \textbf{582} (2007), 169--178}.
\bibitem{Pekeris} C. L. Pekeris, \emph{Stability of the laminar flow through a straight pipe of circular cross-section to infinitesimal disturbances which are symmetrical about the axis of the pipe}, \href{https://doi.org/10.1073/pnas.34.6.285}{Proc. Natl. Acad. Sci. USA \textbf{34} (1948), 285--295}.
\bibitem{Pfenninger} W. Pfenninger, \emph{Transition in the inlet length of tubes at high Reynolds numbers}, in: Boundary Layer and Flow Control (G. V. Lachmann, ed.), Pergamon, 1961, pp.~970--980.
\bibitem{PringleKerswell} C. C. T. Pringle and R. R. Kerswell, \emph{Using nonlinear transient growth to construct the minimal seed for shear flow turbulence}, \href{https://doi.org/10.1103/PhysRevLett.105.154502}{Phys. Rev. Lett. \textbf{105} (2010), 154502}.
\bibitem{PWKseed} C. C. T. Pringle, A. P. Willis and R. R. Kerswell, \emph{Minimal seeds for shear flow turbulence: using nonlinear transient growth to touch the edge of chaos}, \href{https://doi.org/10.1017/jfm.2012.192}{J. Fluid Mech. \textbf{702} (2012), 415--443}.
\bibitem{PWK} C. C. T. Pringle, A. P. Willis and R. R. Kerswell, \emph{Fully localised nonlinear energy growth optimals in pipe flow}, \href{https://doi.org/10.1063/1.4922183}{Phys. Fluids \textbf{27} (2015), 064102}.
\bibitem{RSBH} S. C. Reddy, P. J. Schmid, J. S. Baggett and D. S. Henningson, \emph{On stability of streamwise streaks and transition thresholds in plane channel flows}, \href{https://doi.org/10.1017/S0022112098001323}{J. Fluid Mech. \textbf{365} (1998), 269--303}.
\bibitem{Reynolds} O. Reynolds, \emph{An experimental investigation of the circumstances which determine whether the motion of water shall be direct or sinuous, and of the law of resistance in parallel channels}, \href{https://doi.org/10.1098/rstl.1883.0029}{Philos. Trans. R. Soc. Lond. \textbf{174} (1883), 935--982}.
\bibitem{Romanov} V. A. Romanov, \emph{Stability of plane-parallel Couette flow}, \href{https://doi.org/10.1007/BF01078886}{Funct. Anal. Appl. \textbf{7} (1973), 137--146}.
\bibitem{SCG} H. Salwen, F. W. Cotton and C. E. Grosch, \emph{Linear stability of Poiseuille flow in a circular pipe}, \href{https://doi.org/10.1017/S0022112080000146}{J. Fluid Mech. \textbf{98} (1980), 273--284}.
\bibitem{Schmid} P. J. Schmid, \emph{Nonmodal stability theory}, \href{https://doi.org/10.1146/annurev.fluid.38.050304.092139}{Annu. Rev. Fluid Mech. \textbf{39} (2007), 129--162}.
\bibitem{SH} P. J. Schmid and D. S. Henningson, \emph{Optimal energy density growth in Hagen--Poiseuille flow}, \href{https://doi.org/10.1017/S0022112094002739}{J. Fluid Mech. \textbf{277} (1994), 197--225}.
\bibitem{SHbook} P. J. Schmid and D. S. Henningson, \emph{Stability and transition in shear flows}, \href{https://doi.org/10.1007/978-1-4613-0185-1}{Applied Mathematical Sciences, vol.~142, Springer, New York, 2001}.
\bibitem{SEY} T. M. Schneider, B. Eckhardt and J. A. Yorke, \emph{Turbulence transition and the edge of chaos in pipe flow}, \href{https://doi.org/10.1103/PhysRevLett.99.034502}{Phys. Rev. Lett. \textbf{99} (2007), 034502}.
\bibitem{Serrin} J. Serrin, \emph{On the stability of viscous fluid motions}, \href{https://doi.org/10.1007/BF00284160}{Arch. Ration. Mech. Anal. \textbf{3} (1959), 1--13}.
\bibitem{Sexl} T. Sexl, \emph{Zur Stabilit\"atsfrage der Poiseuilleschen und Couetteschen Str\"omung}, \href{https://doi.org/10.1002/andp.19273881405}{Ann. Phys. \textbf{388} (1927), 835--848}.
\bibitem{SuteraSkalak} S. P. Sutera and R. Skalak, \emph{The history of Poiseuille's law}, \href{https://doi.org/10.1146/annurev.fl.25.010193.000245}{Annu. Rev. Fluid Mech. \textbf{25} (1993), 1--20}.
\bibitem{Taylor} G. I. Taylor, \emph{Dispersion of soluble matter in solvent flowing slowly through a tube}, \href{https://doi.org/10.1098/rspa.1953.0139}{Proc. R. Soc. Lond. Ser. A \textbf{219} (1953), 186--203}.
\bibitem{TCHMMN} L. N. Trefethen, S. J. Chapman, D. S. Henningson, A. Meseguer, T. Mullin and F. T. M. Nieuwstadt, \emph{Threshold amplitudes for transition to turbulence in a pipe}, \href{https://arxiv.org/abs/physics/0007092}{arXiv:physics/0007092 (2000)}.
\bibitem{TTRD} L. N. Trefethen, A. E. Trefethen, S. C. Reddy and T. A. Driscoll, \emph{Hydrodynamic stability without eigenvalues}, \href{https://doi.org/10.1126/science.261.5121.578}{Science \textbf{261} (1993), 578--584}.
\bibitem{WX} Y. Wang and C. Xie, \emph{Uniform structural stability of Hagen--Poiseuille flows in a pipe}, \href{https://doi.org/10.1007/s00220-022-04389-8}{Comm. Math. Phys. \textbf{393} (2022), 1347--1410}.
\bibitem{WXlarge} Y. Wang and C. Xie, \emph{Existence and asymptotic behavior of large axisymmetric solutions for steady Navier--Stokes system in a pipe}, \href{https://doi.org/10.1007/s00205-021-01739-z}{Arch. Ration. Mech. Anal. \textbf{243} (2022), 1325--1360}.
\bibitem{WedinKerswell} H. Wedin and R. R. Kerswell, \emph{Exact coherent structures in pipe flow: travelling wave solutions}, \href{https://doi.org/10.1017/S0022112004009346}{J. Fluid Mech. \textbf{508} (2004), 333--371}.
\bibitem{WZ} D. Wei and Z. Zhang, \emph{Transition threshold for the 3D Couette flow in Sobolev space}, \href{https://doi.org/10.1002/cpa.21948}{Comm. Pure Appl. Math. \textbf{74} (2021), 2398--2479}.
\bibitem{WeiZhangTwoD} D. Wei and Z. Zhang, \emph{Nonlinear enhanced dissipation and inviscid damping for the 2D Couette flow}, \href{https://doi.org/10.2140/tunis.2023.5.573}{Tunis. J. Math. \textbf{5} (2023), 573--592}.
\bibitem{WZZ} D. Wei, Z. Zhang and W. Zhao, \emph{Linear inviscid damping and enhanced dissipation for the Kolmogorov flow}, \href{https://doi.org/10.1016/j.aim.2019.106963}{Adv. Math. \textbf{362} (2020), 106963}.
\bibitem{Yaglom} A. M. Yaglom, \emph{Hydrodynamic instability and transition to turbulence}, \href{https://doi.org/10.1007/978-94-007-4237-6}{Fluid Mechanics and its Applications, vol.~100, Springer, Dordrecht, 2012}.
\end{thebibliography}
\end{document}